\pdfoutput=1
\documentclass[10pt]{amsbook}

\usepackage{amsmath,mathrsfs,eucal,amscd,amsthm,amsfonts,amssymb,latexsym}
\swapnumbers %

\usepackage[noautomatic]{imakeidx}
\makeindex

\makeindex[name=t,title=Index of terms,columns=2]
\makeindex[name=s,title=Index of symbols,columns=2]
\makeindex[name=q,title=Index of open questions,columnsep=18pt]
\newcommand{\openquestionindex}[2]{%
  \index[q]{Q\number\numexpr100000+\value{chapter}*1000+\value{thm}\relax @\ref{#1} #2}}
\newcommand{\openquestionintext}[3]{%
  \phantomsection\label{#1}%
  \index[q]{Q\number\numexpr100000+\value{chapter}*1000+\value{thm}\relax t\the\inputlineno @\hyperref[#1]{#2} #3}}

\usepackage{graphicx}        %

\input xy
\xyoption{all}

\usepackage{hyperref}
\hypersetup{pdftitle={Topological group actions and Banach representations},
  pdfauthor={Michael Megrelishvili}}
\usepackage{graphics,colortbl}
\usepackage{relsize}
\usepackage{enumerate}
\usepackage{aitheoremmark}

\theoremstyle{plain}

\numberwithin{equation}{chapter}

\newtheorem{thm}{Theorem}[chapter]
\newtheorem{theorem}[thm]{Theorem}

\newtheorem{cor}[thm]{Corollary}

\newtheorem{lem}[thm]{Lemma}

\newtheorem{prop}[thm]{Proposition}

\newtheorem{pr}[thm]{Problem}
\newtheorem{problem}[thm]{Problem}

\newtheorem{q}[thm]{Question}
\newtheorem{question}[thm]{Question}

\newtheorem{f}[thm]{Fact}
\newtheorem{fact}[thm]{Fact}

\theoremstyle{definition}
\newtheorem{defin}[thm]{Definition}
\newtheorem{defn}[thm]{Definition}
\newtheorem{definition}[thm]{Definition}

\newtheorem{claim}[thm]{Claim}

\theoremstyle{remark}
\newtheorem{remark}[thm]{Remark}
\newtheorem{remarks}[thm]{Remarks}

\newtheorem{exer}[thm]{Exercise}
\newtheorem{exam}[thm]{Example}
\newtheorem{ex}[thm]{Example}
\newtheorem{example}[thm]{Example}
\newtheorem{examples}[thm]{Examples}

\numberwithin{section}{chapter}

\newcommand{\delete}[1]{} %
\newcommand{\nt}{\noindent}

\newcommand{\sk}{\vskip 0.3cm}
\newcommand{\ov}{\overline}
\newcommand{\nl}{\newline}
\newcommand{\ben}{\begin{enumerate}}
\newcommand{\een}{\end{enumerate}}
\newcommand{\bit}{\begin{itemize}}
\newcommand{\eit}{\end{itemize}}

\def\GL{{\mathrm{GL}}}
\def\RUC{{\hbox{RUC\,}^b}}

\def\F{{\mathrm{E}}}
\def\Is{{\mathrm{Is}}\,}

\def\Homeo{{\mathrm{Homeo}}\,}

\def\d{{\mathrm{dist}}}

\def\QED{\nobreak\quad\ifmmode\roman{Q.E.D.}\else{\rm Q.E.D.}\fi}

\def\obr{^{-1}}

\def\s{{\mathbb S}}

\def\L{{\mathcal{L}}}
\def\calB{\mathcal B}
\def\Sp{{\mathrm{Split}}}

\def\A{{\mathcal{A}}}
\newcommand{\Acal}{\mathcal{A}}
\newcommand{\Bcal}{\mathcal{B}}
\newcommand{\Ccal}{\mathcal{C}}

\newcommand{\Fcal}{\mathcal{F}}

\newcommand{\Pcal}{\mathcal{P}}

\newcommand{\Ucal}{\mathcal{U}}

\newcommand{\Q}{\mathbb{Q}}
\newcommand{\R}{\mathbb{R}}
\newcommand{\C}{\mathbb{C}}
\newcommand{\N}{\mathbb{N}}
\newcommand{\T}{\mathbb{T}}
\newcommand{\E}{\mathbb{E}}
\newcommand{\Z}{\mathbb{Z}}

\def\a{\alpha}

\def\Q{\mathcal{Q}}
\def\C{\mathfrak{C}}
\def\U{\mathcal{U}}
\newcommand{\cU}{\mathfrak{U}}

\def\t{\tau}

\def\eps{{\varepsilon}}

\newcommand{\al}{\alpha}

\newcommand{\ga}{\gamma}
\newcommand{\del}{\delta}

\newcommand{\ep}{\varepsilon}
\newcommand{\sig}{\sigma}

\newcommand{\la}{\lambda}

\newcommand{\om}{\omega}
\newcommand{\Om}{\Omega}

\newcommand{\br}{\vspace{2 mm}}

\newcommand{\rest}{\upharpoonright}

\newcommand{\ch}{\mathbf{1}}
\newcommand{\0}{\mathbf{0}}

\newcommand{\cls}{\rm{cl}}

\newcommand{\co}{\rm{co\,}}

\newcommand{\Aut}{\rm{Aut\,}}

\newcommand{\sgn}{\rm{sgn\,}}
\newcommand{\id}{\rm{id}}

\newcommand{\diam}{\rm{diam\,}}

\newcommand{\card}{\rm{card\,}}

\newcommand{\spann}{\rm{span}}

\def\d{\delta}

\def\g{\gamma}
\def\s{\sigma}

\def\R{{\mathbb R}}

\def\G{\Gamma}

\def\L{{\mathcal{L}}}
\def\A{{\mathcal{A}}}
\def\B{{\mathcal{B}}}

\def\E{{\mathcal E}}
\def\F{{\mathcal F}}

\def\K{{\mathcal K}}

\def\Is{\operatorname{Is}}
\def\Is{\operatorname{Iso}}
\def\Asp{\operatorname{Asp}}
\def\RUC{\operatorname{RUC}}
\def\SUC{\operatorname{SUC}}
\def\LUC{\operatorname{LUC}}
\def\UC{\operatorname{UC}}
\def\WAP{\operatorname{WAP}}
\def\Tame{\operatorname{Tame}}
\def\AP{\operatorname{AP}}
\def\Mol{\operatorname{Mol}}

\newcommand{\lan}{\langle}
\newcommand{\ran}{\rangle}

\newcommand{\nbd}{neighborhood }
\newcommand{\wrt}{with respect to }

\newcommand{\adj}{\rm{adj}}

\def\norm#1{\left\Vert#1\right\Vert}

\def\dl{\delta}

\def\slv{\mathscr}
\def\iff {\ if and only if }
\def\rem{ \overline{ \delta }}
\def\~dl{\overline{ \delta }}
\def\To{\Longrightarrow}
\def\cl{\mathrm{cl}}
\def\!={\neq}
\def\x{\times}

\def\a{\slv{A}}

\def\s{{\mathbb S}}

\def\sp{\qquad}

\def\G {\Gamma}
\def\Sg {\Sigma}
\def\A {\slv{A}}

\def\R {{\mathbb R}}
\def\Q {{\mathbb Q}}

\def\C {{\mathbb C}}
\def\N{{\mathbb N}}
\def\Z {{\mathbb Z}}
\def\G {\Gamma}
\def\Sg {\Sigma}
\def\A {\slv{A}}

\def\a {\alpha}
\def\sna{\mathcal{NA}}

\def\gxa{\lan G,X,\alpha \ran}

\def\Asp{\operatorname{Asp}}
\def\RUC{\operatorname{RUC}}
\def\SUC{\operatorname{SUC}}
\def\LUC{\operatorname{LUC}}
\def\UC{\operatorname{UC}}
\def\WAP{\operatorname{WAP}}
\def\Hilb{\operatorname{Hilb}}
\def\Tame{\operatorname{Tame}}
\def\Is{\operatorname{Is}}
\def\Is{\operatorname{Is}}
\def\SL{\operatorname{SL}}
\def\Aut{\operatorname{Aut}}
\def\Lip{\operatorname{Lip}}

\def\sna{\scriptscriptstyle\mathcal{NA}}

\def\Unif{\operatorname{Unif}}

\email{megereli@math.biu.ac.il}
\urladdr{https://u.math.biu.ac.il/~megereli/}
\begin{document}

\title[]
{Topological group actions and Banach representations}

\author[]{Michael Megrelishvili \\
Bar-Ilan University, Israel \\
Draft, December 2026}

\maketitle
\tableofcontents
\setcounter{tocdepth}{1}

\chapter*{Preface}

We study continuous actions of topological groups and semigroups by
means of Banach representations. This approach provides new tools and
leads to new classes of dynamical systems and functions on groups.

For a Banach space $V$, let $\Is(V)$ denote the group of all surjective
linear isometries of $V$, endowed with the strong operator topology.
This group acts naturally on the weak-star compact dual ball $B_{V^*}$.
Can we realize a given $G$-space $X$ in this way? More precisely,
we seek a Banach space $V$, a continuous homomorphism $G\to\Is(V)$
and an equivariant topological embedding $X\hookrightarrow B_{V^*}$.
The geometry of $V$ enters through the following problem.

\begin{pr} \label{pr:GenActRepr}
Let $\K$ be a class of Banach spaces. For example, $\K$ might consist
of all Hilbert spaces, all reflexive spaces, all Asplund spaces or all
Rosenthal spaces. Which $G$-spaces admit a proper representation on
a space $V\in\K$?
\end{pr}

This question leads to hierarchies of group actions and topological
groups, as well as to geometric characterizations of classes of functions
in terms of matrix coefficients. Here are some applications.

\begin{itemize}
\item Banach hierarchies of actions (Chapter~\ref{s:SmallFam},
Theorem~\ref{t:Bomba}) and of topological groups (Chapter~\ref{ch:TopGr}).
\item Matrix coefficient representations of classical and new classes
of functions (Theorem~\ref{t:matTame}).
\item A geometric proof of Namioka's joint continuity theorem
(Theorem~\ref{t:NamJointCont}).
\item The identification of the Eberlein algebra $\overline{B(G)}$
with $\Hilb(G)$ (Theorem~\ref{t:closure}).
\item A geometric proof of the Ellis--Lawson joint continuity theorem
(Theorem~\ref{f:Lawson}).
\item Criteria for a semigroup compactification to be an operator
compactification (Theorem~\ref{t:conditions-new}).
\item Characterizations of Asplund and Rosenthal Banach spaces in terms
of their enveloping semigroups (Theorems~\ref{t:metr-W}, \ref{t:tame2}
and~\ref{t:W=Ros-c}).
\item Representations of enveloping semigroups (Theorem~\ref{t:Srepr}).
\item A generalization of Ellis' theorem on compact right topological
groups (Theorem~\ref{gen-Ellis}).
\end{itemize}

By a classical theorem of Teleman, every Hausdorff topological group
$G$ is Banach representable. One may take $V=\RUC(G)$. Dynamical
considerations help us distinguish between classes of representing spaces.

\begin{itemize}
\item The additive group $L_4[0,1]$ is reflexively but not Hilbert
representable (Theorem~\ref{main}).
\item The Polish group $H_+[0,1]$ of orientation-preserving
homeomorphisms of the unit interval is Rosenthal representable
(Theorem~\ref{H_+}). All its Asplund representations, in particular
all its reflexive representations, are trivial (Theorem~\ref{t:Asp-triv}).
\item Let $X$ be a circularly ordered compact space. The natural action
on $X$ of the group $H_+(X)$ of circular-order-preserving homeomorphisms,
endowed with the compact-open topology, is Rosenthal representable.
The same holds for the action of the group of order-preserving
homeomorphisms of a linearly ordered compact space (Theorem~\ref{t:CoisWRN}).
\item Let $X$ be a compact topological median algebra of finite rank.
Equip the group $\Aut(X,m)$ of median-preserving homeomorphisms with
the compact-open topology. Both the group and its natural action on $X$
are Rosenthal representable (Theorem~\ref{t:FiniteRankTame} and
Corollary~\ref{c:med-aut}).
In particular, every $f\in\Aut(X,m)$ satisfies Sarnak's \textit{M\"obius
Disjointness Conjecture} (Corollary~\ref{c:med-forward}).
\end{itemize}

On the question of whether every Polish group is Rosenthal representable,
see Question~\ref{q:TGr-RosRepr} and the Notes to Chapter~\ref{ch:TopGr}.

For a topological group $G$, the following algebras of functions arising
from jointly continuous actions on compact spaces form a chain
\[
  \RUC(G)\supseteq\Tame(G)\supseteq\Asp(G)\supseteq\WAP(G)\supseteq\Hilb(G).
\]
Restriction of characters yields factor maps of compact right topological semigroups
\[
  G^{\RUC}\twoheadrightarrow G^{\Tame}\twoheadrightarrow G^{\Asp}
  \twoheadrightarrow G^{\WAP}\twoheadrightarrow G^{\Hilb}.
\]
For each of these semigroups there is an admissible embedding into
the compact right topological semigroup $\E(V)$ associated with a Banach space $V$.
For $G^{\RUC}$ we may take $V=\RUC(G)$. For the remaining four
compactifications we may choose $V$ to be a Rosenthal, Asplund,
reflexive or Hilbert space, respectively. In our treatment of semigroup
compactifications and introversion operators, we draw on the book of
Berglund, Junghenn and Milnes~\cite{BJM}.

Two of our main tools are \emph{fragmentability}, which originated in
Banach space theory (Namioka--Phelps~\cite{NP}, Jayne--Rogers~\cite{JR}),
and the factorization theorem of Davis, Figiel, Johnson and
Pe{\l}czy\'nski~\cite{DFJP}. Banach representations allow us to use
fragmentability systematically in topological dynamics. Here are
some applications.

	\begin{itemize}
\item Hereditary nonsensitivity (HNS) characterized by fragmentability (Lemma~\ref{d:HNS}).
\item Every weakly continuous representation of a locally compact
group on a Banach space, or more generally on a barrelled locally
convex space, is strongly continuous (Theorem~\ref{t:LCweak-strong}).
\item Continuity of the induced actions on the duals of Asplund spaces
(Theorem~\ref{t:dual}).
\item Coincidence of the strong and weak operator topologies
(\textit{lightness}) on certain subgroups of $\GL(V)$
(Theorem~\ref{t:old}), in particular on $\Is(V)$ for every reflexive
$V$ (Corollary~\ref{c:w=s}).
\item The inclusions $\WAP(G)\subseteq\Asp(G)\subseteq\LUC(G)\cap\RUC(G)$
generalizing Helmer's theorem (Theorem~\ref{forasplf}).
\item A generalization of the Ryll--Nardzewski fixed point theorem
(Theorem~\ref{general-fpt}).
\item Characterizations of Rosenthal Banach spaces and tame functions
in terms of eventual fragmentability (Theorems~\ref{f:RosFr}
and~\ref{t:tame-f}).
\end{itemize}

A continuous group action admits a proper Banach representation
precisely when it admits a proper equivariant compactification with
a jointly continuous action. In the first part of the book we study
equivariant compactifications and completions, approximation by inverse
limits and $G$-factorizations. We extend results of Kulpa,
Marde{\accent20 s}i\'c, Nagata, Pasynkov, Smirnov and others to group actions.

Questions posed by de Vries and Smirnov motivated this work. De Vries
showed that if $G$ is locally compact, then every Tychonoff $G$-space
admits a proper $G$-compactification~\cite{Vr-loccom78}.

Metric fan example from \cite{Me-Ex88} gives a negative answer to de Vries' question for general acting groups. Both the acting group
and the phase space are Polish, and the canonical compactification
map is injective but fails to be a topological embedding
(Theorem~\ref{t:notGTych}). In joint work with T.~Scarr~\cite{MeSc98},
we showed that every Polish group that is not locally compact admits
an action on a Tychonoff space with no proper equivariant
compactification (Corollary~\ref{t:PolishV}).
If $G$ is metrizable and locally precompact, then every metrizable
$G$-space admits a proper equivariant compactification
(Theorem~\ref{t:LocPrecompMetr}). Thus Smirnov's
Question~\ref{q:SmirnovQ} has an affirmative answer for metrizable
phase spaces. Pestov~\cite{Pest-Smirnov} answered another question
of Smirnov by constructing a nontrivial action whose greatest
equivariant compactification is a singleton.

The greatest compactification of the Urysohn sphere $\mathbb U_1$
under the action of its full isometry group coincides with its Gromov
compactification (Theorem~\ref{t:Urys}). This result, obtained jointly
with T.~Ibarluc\'ia~\cite{IbMe20}, answers a question of
Pestov~\cite{Pest-Smirnov}.

Let $G_d$ denote $G$ with the discrete topology. Every homeomorphism
of a Tychonoff space $X$ extends to its {\accent20 C}ech--Stone
compactification $\beta X$, so every $G$-action on $X$ extends to a
$G_d$-action on $\beta X$. On a $G_d$-compactification of $X$ the
extended action need not be jointly continuous for the original
topology of $G$. When $G$ is Polish, however, every metrizable
$G_d$-compactification of a $G$-space is a $G$-compactification
(Theorem~\ref{t:MetrComp}).

For locally compact $G$, the maximal $G$-proximity $\beta_G$ on a
Tychonoff $G$-space $X$ can be described using the proximity $\beta$
induced by $\beta X$.
For $A,B\subseteq X$, Corollary~\ref{c:MaxGproximityLocCompG} gives
\[
  A\,\beta_G\,B \quad\Longleftrightarrow\quad
  UA\,\beta\,UB \quad\text{for every identity neighborhood }U\subseteq G.
\]
For every locally compact Hausdorff group $G$, passage to the greatest
ambit of the left translation action preserves dimension. Indeed,
$\dim\beta_G G=\dim G$ (Theorem~\ref{q:AntMegr}).

Chapter~\ref{ch: FreeTopG-sp} is devoted to \textit{free topological
$G$-groups} $F_G(X)$, introduced in~\cite{Me-FreeTGr96}. One application
concerns epimorphisms. Answering a question of K.~Hofmann,
Uspenskij~\cite{Usp-epic} showed that an epimorphism of Hausdorff
topological groups can have nondense image. Pestov's criterion for
epimorphisms uses free topological
$G$-groups~\cite{Pest-epic,Pe-where99}. If $G$ is locally compact
and $X$ is a Tychonoff $G$-space, then $F_G(X)$ is just the free
topological group $F(X)$ with the induced action
(Corollary~\ref{t:LC-F}). This can fail even for a Polish group $G$
(Example~\ref{ex:failure-free}).

\sk
Chapter~\ref{s:SmallFam} relates three classes of compact metrizable
$G$-systems to the geometry of their representing spaces
(Theorem~\ref{t:Bomba}). Such a system is weakly almost periodic
precisely when it admits a proper representation on a separable
reflexive space~\cite{Me-FRepres03}. The corresponding scalar result
characterizes weakly almost periodic functions on any topological
group as matrix coefficients of representations on reflexive spaces
(Theorem~\ref{t:matTame}).

A.~K\"ohler~\cite{Ko} introduced tame systems under the name
\emph{regular systems}. The corresponding Banach spaces are the
Rosenthal spaces, those containing no isomorphic copy of $\ell_1$.
In joint work with E.~Glasner~\cite{GM-rose12}, we showed that a
compact metrizable $G$-system is tame precisely when it admits a
proper representation on a separable Rosenthal space. Tame systems
also arise in coding theory, in the study of substitutions and
tilings, and in model theory.

By Corollary~\ref{c:med-forward}, every tame compact $\N_0$-system
satisfies Sarnak's conjecture (see~\eqref{eq:med-Mobius}). In
particular, this holds for every continuous median endomorphism of a
compact topological median algebra of finite rank.

Between these two classes lie the hereditarily nonsensitive (HNS)
systems, which E.~Glasner and I studied in~\cite{GM-hns06}. A compact
metrizable $G$-system $X$ is HNS precisely when it admits a proper
representation on a separable Asplund space. Equivalently, its Ellis
enveloping semigroup $E(X)$ is metrizable
(Glasner--Megrelishvili--Uspenskij~\cite{GMU08},
Theorem~\ref{t:GMU}). For representations of isometric group actions
on Lipschitz-free spaces, see Chapter~\ref{s:LipFree}.

\sk I began writing this book in 2019. It draws on my Ph.D.
thesis~\cite{Me-diss85} on $G$-compactifications and uniform $G$-spaces,
which I wrote in Russian, and on my subsequent work on representations
of topological groups and group actions~\cite{Me-FRepres03}.

Topological dynamics occupies a central place in this book. The
chapters on this subject grew out of my joint papers with Eli
Glasner~\cite{GM-hns06,GM-NewAlg08,GM-rose12,GM-fixp12,
GM-AffComp13,GM-survey14,GM-Event-tame16,GM-MoreTame18,
GM-CircOrd18,GM-D,GM-UltraHom19,GM-TC} and the paper
we wrote with V.V.~Uspenskij~\cite{GMU08}. The book contains many
new results and open problems.

I have aimed for a self-contained exposition accessible to doctoral
students. Some of the material is presented as exercises, with hints
or solutions for selected exercises. The book includes indexes of
terms, symbols and open questions. I welcome suggestions and
corrections to this draft.

While completing this draft (December 2026), I learned of
D.R.~MacIver's project
\href{https://github.com/DRMacIver/topology-by-example}{\emph{Topology by Example}},
which reports AI-assisted solutions, formalized in
\href{https://lean-lang.org/}{Lean~4}, to several questions discussed
in this book. I have retained their original formulations, indicating the reported answers where appropriate.

\newpage
\nt\textbf{Acknowledgments}

I thank my doctoral supervisor, Alexander Elashvili, for showing me
the beauty of algebra, and Yu.~M.~Smirnov and J.~de~Vries for
introducing me to equivariant topology. I am especially grateful
to my friend and co-author Eli Glasner, who helped me find my own
direction in topological dynamics. Most of the results on dynamical
systems in the second part of this book come from papers we have
published together since 2006.

I thank my co-authors D.~Dikranjan, V.~Pestov, M.~Shlossberg and
V.~Uspenskij for their friendship, help and inspiration over many years.
I am also grateful to S.~Antonyan, R.~N.~Ball, M.~C\'uth, M.~Doucha,
J.~Galindo, L.~Google, T.~Ibarluc\'ia, M.~Komisarchik, K.~Kozlov,
W.~Kulpa, J.~van Mill, A.~Leiderman, C.~Petitjean, T.~Scarr,
L.~Stoyanov and M.~Tkachenko for their help and influence.
M.~Komisarchik made many helpful suggestions and corrections.
V.~Pestov repeatedly encouraged me to write this book.

I gratefully acknowledge the support of the Israel Science Foundation
(grant 1194/19). I thank my family for their patience and love,
and my son Yosef Megrel for the technical guidance that helped me
make better use of AI tools.

\sk
\filbreak
\begin{samepage}
\nt\textbf{Declaration of generative AI use.}
I used ChatGPT and OpenAI Codex in preparing and revising this book.
Their assistance was essential in strengthening some known results and
improving several proofs. I use the mark \AIproofmark[OpenAI Codex]
where OpenAI Codex made a substantial contribution to a proof.
OpenAI Codex helped me prove the results
numbered \ref{q:Gnorm}, \ref{t:LocPrecompMetr}, \ref{q:Furst-Sc}, \ref{t:diag-balanced},
\ref{q:AntMegr},
\ref{ex:failure-free}, \ref{ex:failure-linear}, \ref{t:free-image},
\ref{t:Z-intro-generated}, \ref{t:FU-NA}, \ref{c:FU-central},
\ref{ex:FU-Heisenberg}, \ref{c:FU-extension},
\ref{p:Hilb-compact-factor}, \ref{t:Hilb-cascade-factor}, \ref{q:adj=suc},
\ref{c:adj-SIN}, \ref{t:adj-proper-SUC},
\ref{t:nonWRN-E}, \ref{t:strongly-monotone-circular},
\ref{t:circular-cascades}, \ref{l:med-uniform-separation}, \ref{p:med-Roller},
\ref{t:med-orbit-test}, \ref{ex:med-WAP-Roller},
\ref{t:six-circular}, \ref{r:gap-full}, \ref{ex:gap-trivial},
\ref{t:discrete-conv-int-tame}, \ref{p:Graev-DLP},
\ref{t:TopomCompleteness}, \ref{p:horo-fixed}, \ref{p:horo-HNS},
\ref{ex:horo-HNS}, \ref{p:horo-tree},
\ref{t:conj-powers}, \ref{p:matrix-conj-alg}. %

I take full responsibility for the content of the book.
\end{samepage}

\vskip 0.8cm
\nt December 2026, Rishon Lezion, Israel\par
\nt Michael Megrelishvili\par
\nt \href{mailto:megereli@math.biu.ac.il}{\texttt{megereli@math.biu.ac.il}}\par
\nt \url{https://u.math.biu.ac.il/~megereli/}

\let\cleardoublepage\clearpage
\chapter*{Summary of notation}

Topological spaces are always assumed to be completely
regular. Mostly (but not always)  we assume, in addition, that the spaces are Hausdorff, i.e., Tychonoff.
 "Compact" will mean "compact and Hausdorff".
The closure of a subset $A \subset X$ %
is denoted by $\overline{A}$ or ${\cls}(A)$.
For the interior operator we write $int(A)$.
For every subset $A$ of a topological space $X$ we denote by $N_A$
or $N_A(X)$ the set of all neighborhoods (in short: nbds) of $A$
in $X$.
A topological space is {\em perfectly normal} if it is normal and every closed subset is a $G_\del$ set.
As usual, \emph{hereditarily Baire} means that every closed subspace is a Baire space.
A function $f\colon X \to Y$ is \emph{Baire class 1 function} if the inverse image $f^{-1}(O)$ of every open set is
$F_\sigma$ in $X$.
A topological space $X$ is said to be \emph{Polish}\index[t]{Polish space} if it admits a complete separable metric.
For Polish spaces $X$ a real valued function $f\colon X \to \R$ is Baire class 1 iff $f$ is a pointwise limit of a sequence of continuous functions.

All cardinal invariants are assumed to be infinite. For a topological space $X$ denote by $w(X)$, $l(X)$, $d(X)$, $c(X)$ weight, lindelof degree, density, cellularity of $X$, respectively.

Banach spaces and locally convex vector spaces are over the
field $\R$ of real numbers.
When $V$ is a Banach space we denote by $B$, or $B_V$,
the closed unit ball of $V$. $B^*=B_{V^*}$ and $B^{**}:=B_{V^{**}}$ will denote the
weak$^*$ compact unit balls in the dual $V^*$ and second dual
$V^{**}$ of $V$ respectively. %
For a subset $A$ of a Banach space we denote by
$sp(A)$ and $\overline{sp}^{norm} (A)$
the linear span and the norm-closed linear span of
$A$
respectively.
We denote by %
$co (A)$ and $\overline{co} (A)$ the convex hull and the closed convex hull of a set $A$, respectively.
If $A \subset V^*$ is a subset of the dual space $V^*$
we usually use
the weak$^*$ topology on $A$ and %
$\overline{co} ^{w^*} (A)$ will denote the $w^*$-closure of $co (A)$ in $V^*$.

For a metric space $M$ we denote by $\Is(M)$ the group of all onto isometries $M \to M$. However, for a Banach space $V$ the symbol $\Is(V)$ usually will mean the group of all linear onto isometries $V \to V$.
For a topological space $X$ we denote by $C(X)$ the Banach algebra of real
valued continuous and \textit{bounded} functions equipped with the supremum norm. For a subset $A \subset C(X)$ we denote by
$\lan A \ran$ the smallest unital (i.e., containing the constants) closed subalgebra of $C(X)$ containing $A$.

Unless otherwise stated, $G$ denotes a topological group.
By a \emph{$G$-space} we mean a topological space $X$ with a jointly
continuous action $G\times X\to X$. A compact $G$-space is called
a \emph{$G$-flow}. We write $G_d$ for $G$ with the discrete topology.

\let\cleardoublepage\clearpage
\chapter{Actions and compactifications}\label{ch:actions}

A \emph{topological transformation semigroup} is a jointly continuous
	action of a topological semigroup $S$ on a topological space $X$.
We will also consider separately continuous actions of
semitopological semigroups. For topological groups we usually
write $G$ in place of $S$.

In this chapter and the next we investigate the following problems:

\begin{itemize}
	\item [(A)] Characterize equivariant compactifications
	of semigroup actions.
	\item [(B)] For instance, what about corresponding
	proximities and a possible equivariant generalization of  Smirnov's
	theorem?
	\item [(C)] When a given action satisfies the normality
	conditions in the spirit of the classical Urysohn and Tietze
	theorems?
\end{itemize}

One of our main objects is the dynamical analogue of the
compactification concept. Compactifiability of topological spaces
means the existence of topological embeddings into compact
Hausdorff spaces (i.e., Tychonoff spaces). For the compactifiability of actions we require in
addition the continuous extendability of the original action.
Compactifiable $G$-spaces are known also as $G$-\emph{Tychonoff}
\emph{spaces}.

The compactifications of a Tychonoff space $X$ can be described in
several ways:
\bit
\item  Banach unital subalgebras of $C(X)$
(Gelfand-Kolmogoroff 1-1 correspondence) \cite{GK});
\item
Completion of totally bounded %
uniformities on $X$ (Samuel compactifications);
\item
Proximities on $X$ (Smirnov's Theorem).
\eit
It is well known (see for example \cite{Br,AS,DPS,Vr-Embed77,Vr-loccom78,Me-EqComp84,Me-cs07})
that the first two correspondences admit dynamical generalizations
in the category of $G$-spaces.
Instead of continuous bounded functions, we should use special
subalgebras of generalized right uniformly continuous functions (in other terminology, $\pi$-uniform functions)
and instead of precompact uniformities, we need
now precompact \emph{equiuniformities} (Definition
\ref{d:equiun}).

Now about the third case  -- the description by proximities. In the
case of $G$-spaces, group actions, it was initiated by Smirnov
himself, extending in \cite{AS} his classical purely topological results from Tychonoff spaces to the case of group actions.
We will see that there exists a natural generalization of Smirnov's
Theorem for semigroup actions in terms of $S$-proximities, special
action compatible proximities on $X$.

A closely related theme is the equivariant
normality of actions. The existing functional and topological
characterizations of usual normality admits a dynamical
generalization for group actions; see
\cite{Me-diss85,Me-EqComp84,MeSc98}.
Later some natural generalizations for semigroup
case appeared in \cite{BH96}.

We give here a self-contained and unified exposition of some new
and old results around three problems (A), (B) and (C) mentioned above.
We obtain several results which concentrate on similarities
between group and semigroup cases. On the other hand we give also
relevant contrasting counterexamples.

Working with (equivariant) compactifications we see that they closely are related to weak-star continuous representations on dual Banach spaces. Later in Chapters~\ref{s:SmallFam} and~\ref{ch:TopGr} we study representations of actions and groups on abstract Banach spaces. In some cases this approach leads to remarkable links between certain important classes of actions and Banach spaces with good geometry.

\section{Preliminaries}

\subsection{Semigroups and actions}
\label{s:SemActIntro}

Let $S$ be a semigroup which is also a topological space.
Then $S$ is said to be
	\ben
	\item \emph{topological semigroup}\index[t]{topological semigroup} if the multiplication map:
	$S \times S \to S$ is continuous;
	\item \emph{semitopological}\index[t]{semitopological semigroup} if the multiplication is separately continuous;
	\item \emph{right topological}\index[t]{right topological semigroup} if every right translation $\rho_a\colon S \to S, s \mapsto sa$ is continuous;
	\item \emph{left topological}\index[t]{left topological semigroup} if every left translation $\lambda_a\colon S \to S, s \mapsto as$ is continuous;
	\item %
	\emph{admissible}\index[t]{admissible semigroup} if $S$ is right topological and $\Lambda(S)$ is dense in $S$, where
	the subset \nl $\Lambda(S):=\{a \in S: \ \la_a \ \text{is continuous}\}$
	is called the \emph{topological center} of $S$.
	\een

As usual, ``topological group" means a group with a topology such that the  multiplication and the inversion both are continuous.

Let $S$ be a semigroup with a neutral element $e$ (i.e. $S$ is a monoid).
Let $\pi\colon S \times X \to X$ be a {\it left action} of $S$ on a
topological space $X$. This means that
$ex=x$ and $s_1(s_2x)=(s_1s_2)x$ for all $s_1, s_2 \in S$ and $x \in X$, where
as usual, we write $sx$ instead of $\pi(s,x)$. %
For a semigroup without a neutral element only the identity $s_1(s_2x)=(s_1s_2)x$ is required.
We write $S^1=S$ if $S$ is a monoid. Otherwise $S^1$ denotes the monoid obtained by adjoining an isolated identity $e$ to $S$. Every action of $S$ on $X$ extends uniquely to a unital action of $S^1$ by putting $ex=x$.

For $U\subset S$ and $A\subset X$ define
$UA:=\{ua: \ (u,a) \in U\times A\}$.
For every $(s,x) \in S \x X$ we
define $s\obr x:=\{y \in X: sy=x\}$ and for $A \subset X,$
$$s\obr
A:=\bigcup\{s\obr a : a \in A\}=\{y \in X: sy \in A\},$$
$$U\obr A:=\bigcup\{u\obr
A: \ u\in U\}=\{x \in X: \\ Ux \cap A \neq \emptyset\},$$
$$U \star A:=\bigcap\{u\obr A: \ u \in U\}.$$
\phantomsection\label{l:-1}Clearly $U_1\subseteq U_2$ implies $U_1^{-1}A\subseteq U_2^{-1}A$, and
$(U_1U_2)^{-1}A=U_2^{-1}(U_1^{-1}A)$ for all $U_1,U_2\subseteq S$.

\begin{remark} \label{r:closureRTS}
Let $A$ be a subsemigroup of a right topological semigroup $S$.
If $A \subset \Lambda (S)$ then the closure $\cls (A)$ again is a  semigroup (right topological).
In general, $\cls(A)$ is not necessarily a subsemigroup of $S$
even if $S$ is compact right topological and $A$ is a left ideal. Also $\Lambda(S)$ may be empty for general compact right topological semigroup $S$. See \cite[p. 29]{BJM}.
\end{remark}

 Let $\pi \colon S \times X \to X, (s,x) \mapsto sx$
be a (left) action of a semitopological semigroup $S$ on a topological space $X$.
As usual, we say that the triple $(S,X,\pi)$, or $(S,X)$
(or $X$, when $S$ and $\pi$ are understood), is an $S$-\emph{space} if the
action is at least separately continuous.
This means that for every $s_0 \in S$ and $x_0 \in X$ the $s_0$-translation
$\breve{s}_0=\lambda_{s_0}\colon X \to X$, $x\mapsto s_0x$, and the orbit map $\tilde{x}_0=\rho_{x_0}\colon S\to X$, $s\mapsto sx_0$, are continuous.

Usually, \textit{dynamical $S$-system} will mean that, in addition, $X$ is compact.
When the acting group is the group of integers $\Z$, we sometimes refer to
$\Z$-systems as {\em cascades}.

For a topological group $G$, a $G$-space has a jointly continuous
action and a $G$-flow is a compact $G$-space.
For a $G$-system the continuity assumptions are those stated in the context.
In several definitions neither the topology of $G$ nor joint continuity
of the action is essential.

A {\it right action} $(X,S)$ can be defined analogously. If
$S^{op}$ is the {\it opposite semigroup} of $S$ with the same
topology then $(X,S)$ can be treated as a left action $(S^{op},X)$
(and vice versa).

Let $h\colon S_1 \to S_2$ be a monoid homomorphism, $S_1$ act on
$X_1$ and $S_2$ on $X_2$. Then a map $f\colon X_1 \to X_2$ is said to be
$h$-{\it equivariant} (or, the pair $(h, f)$ is {\it
	equivariant}) if $f(sx)=h(s) f(x)$ for every $(s,x) \in
S_1 \times X_1$. For $S_1=S_2=S$ and $h=id_S$, we call $f$ an {\it $S$-map}. Equivariance alone imposes no continuity condition.
$(h,f)$
is {\it proper} if $f$ is a topological embedding.
The map $h\colon S_1 \to S_2$ is a {\it co-homomorphism} (anti-homomorphism) iff $S_1 \to
S_2^{op}, s \mapsto h(s)$ is a homomorphism.

Given $x \in X$, its \emph{orbit} is the set $Sx=\{sx : s \in S\}$ and the closure of
this set, ${\cls}(Sx)$, is the {\em orbit closure} of $x$.
A point $x$ with
${\cls}(Sx) = X$ is called a {\em topologically transitive point},
and the set of all such points is denoted by $X_{tr}$. We say that
the system is {\em topologically point transitive}
when $X_{tr}$ is not empty. The system is called
{\em minimal} if $X_{tr} = X$.

A topologically point transitive dynamical $S$-system $(X, x_0)$ together with a distinguished point $x_0 \in X_{tr}$,
so that $X = {\cls} (Sx_0)$, is sometimes called an {\em ambit}.

An action $G \times X \to X$ of a group $G$ on a nonempty space $X$ is \textit{(algebraically) transitive} if $Gx=X$ for every (equivalently, for some) $x \in X$.
A topological space $X$ is said to be \textit{homogeneous} if the action of the homeomorphism group $H(X)$ on $X$ is transitive.

\begin{exer} \label{exer:basis} \cite[Proposition 1.21]{RD}
\begin{itemize}
	\item [(A)] For every topological group $G$ and every local basis $\gamma$ at $e$ we have:
	\ben
	\item  $\forall U_1, U_2 \in \gamma \ \exists V \in \gamma \ V \subset U_1 \cap U_2$;
	\item $\forall U \in \gamma \ \exists V \in \gamma \ V^2 \subset U$;
	\item $\forall U \in \gamma \ \exists V \in \gamma \ V^{-1} \subset U$;
	\item $\forall U \in \gamma \ \forall a \in G \ \exists V \in \gamma \ aVa^{-1} \subset U$.
	\een
	\item [(B)] Let $\gamma$ be a nonempty family of subsets of a group $G$ such that $e \in U$ for every $U\in\g$ and $\g$ satisfies conditions (1)--(4) from (A). Then there exists a unique group topology $\tau$ on $G$ such that $\g$ is a local basis at $e$. It is Hausdorff iff $\bigcap\g=\{e\}$.
\end{itemize}

Hint: The desired topology $\tau$ is defined as follows:
$$
\tau=\{O \subset G: g \in O \Rightarrow \ \exists V \in \g \  gV \subset O\}.
$$
\end{exer}

Every continuous action $\pi: G \times X \to X$ induces the continuous action
$\pi \colon G/ker(\pi) \ \times X \to X,$
where $ker(\pi)=\{g \in G: gx=x \ \forall x \in X\}$. We say that $\pi$ is \textit{topologically exact}
(for short: t-exact)\index[t]{t-exact} if $\pi$ is algebraically exact, i.e., $ker(\pi)=\{e\}$ and there is no strictly coarser group topology on $G$ that remains $\pi$ continuous. For example, the left action $G \times G \to G$ is t-exact for any topological group $G$.

\sk
Let $A$ be a subset of $X$ and $P$ is a family of subsets in $X$. We write $A \succ P$ if $A$ is a subset of at least one $B \in P$.
Let $P$ and $Q$ be two coverings of a set $X$. We say that $Q$ is a \textit{refinement} of $P$ and write
$Q \succ P$ if $A \succ P$ for every $A \in Q$.
Define also
$$
P \wedge Q:=\{A \cap B: A \in P, B \in Q\}.
$$

Let $P$ be a covering of a set $X$ and let $A \subset X$. The \textit{star of $A$ with respect to $P$} is the set
$$
st(A,P)=\cup\{u \in P: u \cap A \neq \emptyset\}.
$$
For the singleton $A:=\{a\}$ we simply write $st(a,P)$.
So, $st(a,P)=\cup\{u \in P: a\in u\}$.
The collection $$P^*:=\{st(A,P): A \in P\}$$ is a covering and is called the \textit{star of $P$}. Always, $P \succ P^*$.
If $P^* \succ Q$ then we say that $P$ is a star-refinement of $Q$. Sometimes we write $P \succ_* Q$ instead of $P^* \succ Q$.

A \textit{relation} $R$ on a set $X$ is a subset of $X \times X$. The inverse relation to $R$ is
$$R^{-1}:=\{(x,y) \in X \times X: (y,x) \in R\}.$$ If $R_1, R_2$ are two relations on $X$ then their composition is defined as:
$$R_1 \circ R_2:=\{(x,z) \in X \times X: \ \text{there exists} \ y \in X \ \text{such that} \ (x,y) \in R_1, (y,z) \in R_2\}.$$
Denote by $\triangle_X:=\{(x,x): x \in X\}$ the \textit{diagonal} of $X \times X$.

\subsection{Uniform spaces}\label{sb:Unif}

Recall that there are two main axiomatics for uniform spaces. One is based on entourages
invented by A. Weil (see for example, \cite{Kelley,Eng, RD}).
We use also equivalent approach to the theory of uniform
spaces through coverings as in Isbell \cite{Isb} (which comes from J. Tukey).
Mostly (but not always) $\cU$ will be the notation of covering uniformity and $\U$ of the entourage uniformity.

\index[s]{$\Theta(V)$}

\begin{defin}\label{d:ent-unif} %
	\emph{A uniformity}\index[t]{uniformity (by entourages)} $\mathcal{U}$ on $X$ is a nonempty family of relations on $X$
	satisfying the following axioms:
	\bit
	\item [(U0)] If $\eps \in \U$ then $\Delta_X \subset \eps$;
	\item [(U1)]
	if $\eps \in \mathcal{U}$ and $\eps \subset \dl$, then $\dl \in
	\mathcal{U}$;
	\item [(U2)]
	if $\eps_1,\eps_2 \in \mathcal{U}$ , then $\eps_1 \cap \eps_2 \in
	\mathcal{U}$;
	\item [(U3)]
	if $\eps \in \mathcal{U}$ , then $\eps^{-1} \in \mathcal{U}$;
	\item[(U4)]
	for every $\eps \in \mathcal{U}$ there exists $\dl \in \mathcal{U}$ such
	that $\dl^2:= \dl \circ \dl \subseteq \eps.$ %
	\eit
	The pair $(X, \mathcal{U})$ is called a \emph{uniform structure} and every $\eps \in \U$ is an \textit{entourage}\index[t]{entourage uniformity} on $X$.

	If $\U$, in addition, satisfies the following axiom:
	\bit
	\item [(U5)]
	$\underset {\eps \in \mathcal{U}}{\bigcap} \eps=\triangle_X$;
	\eit
	then $\U$ will be referred as a {\it separated} or, {\it Hausdorff} uniformity.
	Following \cite{Isb}, sometimes we use the term ``pre-uniformity" instead of ``uniformity" speaking about not necessarily Hausdorff uniformities.
\end{defin}

Let us say that a uniformity ${\mathcal U}$ on $X$ is \emph{discrete} if
$\Delta_X \in {\mathcal U}$.

 The uniform structure of a pseudometric $d$ is defined by $u(d)$ or, $\U_d$.

A subfamily $\mathcal{B} \subset {\mathcal U}$ such that each $\eps \in {\mathcal U}$ has a refinement $\delta \subset \eps$ with
$\delta \in \mathcal{B}$, is said to be a (uniform) \emph{base} of ${\mathcal U}$.
The \emph{weight} $w(\U)$ is the least infinite cardinal $\lambda$ such that $\U$ has a base of cardinality $\leq\lambda$.
Recall that $\U$ is pseudometrizable iff $w(\U)=\aleph_0$. In this case it is metrizable iff it is separated.
A family of entourages is a \textit{subbase} if its finite intersections form a base. For coverings the corresponding finite operations are the common refinements $P_1\wedge\cdots\wedge P_n$.

\begin{lem} \label{l:UnifBasis} \rm{(see, for example, \cite[Prop. 0.8]{RD})}
	A nonempty family $\mathcal{B}$ of relations on $X$ is a base of some uniformity $\U$ iff the following conditions are satisfied:
	\begin{itemize}
		\item [(1)] $\forall \eps \in \mathcal{B}$ \ $\Delta_X \subset \eps$;
		\item [(2)] $\forall \eps \in \mathcal{B}$ \ $\exists \delta \in \mathcal{B}$ \ $\delta \subset \eps^{-1}$;
		\item [(3)] $\forall \eps, \delta \in \mathcal{B}$ \ $\exists \gamma \in \mathcal{B}$ \ $\gamma \subset \eps \cap \delta$ ($\mathcal{B}$ is a filter base);
		\item [(4)] $\forall \eps \in \mathcal{B}$ \ $\exists \delta \in \mathcal{B}$ \ $\delta \circ \delta \subset \eps$.
	\end{itemize}
\end{lem}

Recall that for every compact Hausdorff space $K$ there exists a unique topologically compatible uniformity $\U_K$. The set of all neighborhoods of the diagonal $\triangle_K$ in $K \times K$ is a base of $\U_K$.
  A topological space $X$ admits a topologically compatible Hausdorff  uniformity iff $X$ is (Tychonoff) iff $X$ is a subspace of a compact Hausdorff space iff $X$ admits a proper compactification.

\sk
Now we recall the coverings approach to the definition of uniform spaces.

\begin{defin} \label{d:cov-unif}[coverings approach]
	Let $\cU$ be a nonempty family of coverings of a set $X$.
	Then $\cU$ is said to be a \textit{(covering) uniformity}\index[t]{covering uniformity} on $X$ if:
	\begin{itemize}
		\item [(C1)] $P,Q \in \cU$ implies that $P \wedge Q \in \cU$;
		\item [(C2)] $P \in \cU$ and $P \succ Q$ imply that $Q \in \cU$;
		\item [(C3)] every element in $\cU$ has star-refinement in $\cU$ (meaning that for every  $Q \in \cU$ there exists $P \in \cU$ such that $P^* \succ Q$).
	\end{itemize}
\end{defin}

As to the link between two approaches note that
every uniform covering $P \in \cU$ induces the corresponding entourage
$$\tilde{P}:=\cup \{A \times A: A \in P\}.$$
Every entourage $\eps \in \U$ induces the corresponding \textit{$\eps$-uniform cover}
$\{\eps(x): x \in X\},$
where
$\eps(x):=\{y \in X: (x,y) \in \eps\}.$

\begin{lem} \label{l:UnifBasiscpov}
	A nonempty family $\mathcal{B}$ of coverings of $X$ is a base of some uniformity $\cU$ iff
	\begin{equation}
	\forall P_1,P_2 \in \mathcal{B} \ \exists P_3 \in \mathcal{B} \ \ P_3 \succ_* P_1 \wedge P_2.
	\end{equation}
\end{lem}

\sk
Each uniformity $\U$ on $X$ defines a topology $top(\U)$ on $X$ as follows: a subset $A \subset X$ is open iff for each $a \in A$ there exists $\eps \in \U$ such that $\eps(a) \subset A$.
In terms of coverings, $A$ is open iff for each $a\in A$ there exists $P\in\cU$ such that $st(a,P)\subset A$.

For a nonempty
subset $A \subset X$ denote $\eps(A)=\cup \{\eps(a): \ a \in A\}$.

Let $(X,\tau)$ be a topological space and $\mathcal{U}$ be a uniformity on the set $X$.
Then we say that $\mathcal{U}$ is \emph{continuous} if $top(\U) \subset
\tau$ and (topologically) \emph{compatible} if $top(\U) = \tau$.

A map $f\colon (X_1,\cU_1) \to (X_2,\cU_2)$ between two uniform spaces is said to be \textit{uniform} (or, uniformly continuous) if the preimage
$f^{-1}(P) \in \cU_1$ for every uniform cover $P \in \cU_2$ (similarly, in terms of entourages).
Notation: $f \in \rm{Unif}(X_1,X_2)$.

 For every family $\Gamma$ of maps $\{f_i\colon X \to Y_i: i \in I\}$, into uniform spaces $(Y_i, \U_i)$
the set of the entourages (preimages)
$$
[i,\eps]:=\{(x_1,x_2) \in X \times X: (f_i(x_1),f_i(x_2)) \in \eps\},
$$
where $i \in I$ and $\eps \in \U_i$,
serves as a subbase of some uniformity on $X$, which
is called a \textit{weak uniformity} (or, \textit{initial uniformity}) on $X$ generated by $\Gamma$.
This is the coarsest uniformity on $X$ which makes all $f_i$ uniformly continuous.

In particular, we have the following important particular cases:  a) \textit{uniform subspace}; b) \textit{product of uniform spaces}; c) \textit{supremum of uniformities}; d)
every family $\{\rho_i : i \in I\}$ of pseudometrics on $X$ generates the corresponding weak uniformity.

\begin{remarks} \label{r:Weil} \
	\begin{enumerate}
		\item By a classical result of A. Weil (see for example, \cite[p. 12]{RD}) every %
		 uniformity $\mathcal{U}$ can be generated by a system $\{\rho_i\}$ of pseudometrics (such that $\rho_i \leq 1$).
		\item $\mathcal{U}$ is a pseudometrizable uniformity iff one may find a pseudometric $\rho \leq 1$ which generates $\mathcal{U}$  iff $w(\mathcal{U})=\aleph_0$.
		\item For every entourage $\eps \in \U$ there exists a bounded $\U$-uniformly continuous pseudometric $\rho \leq 1$ on $X$ such that
		$
		\rho(x_1,x_2) < 1 \Rightarrow (x_1,x_2) \in \eps.
		$
		Turning to the associated metric space, it is equivalent to say that
		there exists a bounded metric space $(M,d)$ and a uniform (onto) map $f\colon X \to M$ such that
		$
		d(f(x_1),f(x_2)) < 1 \Rightarrow (x_1,x_2) \in \eps.
		$
		\item \label{f:RefintoMetr} %
		In terms of uniform coverings (3) can be reformulated as follows:
		for every uniform covering $\eps$ of a uniform space $(X,\cU)$ there exist: a bounded metric space $(M,d)$ and a uniform onto map $f\colon X \to M$ such that
		$\{f^{-1}(B(a,1)): a \in M\} \succ \eps.$
		\item 	For every point $a \in X$ in $(X,\mathcal{U})$ and every closed subset $M \subset X$ such that $a \notin M$ there exists a $\mathcal{U}$-uniformly continuous bounded map $f\colon X \to [0,1]$ such that $f(a)=0, f(x) =1 \ \forall x \in M$. %
		\item Every uniform space $\mathcal{U}$ in its  topology $top(\mathcal{U})$ is Tychonoff iff it is Hausdorff iff it is $T_0$.
		\item For every subset $A$ in a uniform space $(X,\U)$ we have
		$$
		cl(A)=\cap \{\eps(A): \eps \in \mathcal{B}\}
		$$
		where $\mathcal{B}$ is a base of $\U$.
		\item There is a base of entourages open in $X\times X$ and also a base of closed entourages. In terms of coverings, there is a base consisting of covers by open subsets of $X$ and likewise one consisting of covers by closed subsets of $X$.
	\end{enumerate}

\end{remarks}

\sk

A subset $A \subset X$ is \emph{$\eps$-dense} \wrt an
entourage $\eps \in \mathcal{U}$ if
$\{B(x, \eps): \   x \in A\}$ is a covering of $X$.
A uniform space $(X,\mathcal{U})$ is {\it totally bounded}
if every ${\eps} \in \U$
admits a \textbf{finite} $\eps$-dense subset ($\eps$-net).
In terms of coverings a uniform space $(X,\cU)$ is totally bounded if $\cU$ has a (sub)base $\mathcal{B}$ where each $P \in \mathcal{B}$ is a finite cover.

          A Hausdorff uniform space $(X,\mathcal{U})$ is \textit{precompact} iff
          the completion is compact.

\sk
\nt\textbf{Uniform dimension, point-finite coverings and cardinal bounds}
\par\nopagebreak
         For a covering $P$ of $X$ we define the order \index[s]{$ord_x(P)$}
         $$ord_x(P):=|\{A \in P: x \in A\}| \ \text{and} \
         ord(P):=\sup \{ord_x(P): x \in X\}.$$

        If $\cU$ contains a base consisting of covers $P$ with $ord(P) \leq n+1$, where $n$ is a given nonnegative integer, then we say that the (uniform) dimension $\dim(\cU) \leq n$.
        We write $\dim(\cU) = \infty$ if $\dim (\cU) \geq n$ for every $n \in \N$.
        For compact spaces this gives just the usual topological covering dimension $\dim$.
        In the notation of \cite[Ch. V]{Isb}, this is the large uniform dimension $\Delta d$. Completion preserves $\Delta d$. The dimension of the Samuel compactification is the dimension $\delta d$ defined using finite uniform covers: $\delta d\leq n$ iff every finite uniform cover has a finite uniform refinement of order $\leq n+1$. When $\Delta d$ is finite, $\delta d=\Delta d$, so the Samuel compactification also preserves the dimension in this case.

         We say that $P$ is \textit{point-finite}\index[t]{point-finite covering} if $ord_x(P)$ is finite for every $x \in X$ and $\cU$ is point-finite if $\cU$ has a base where every covering is point-finite.

Every finite uniform covering admits a finite uniform star-refinement
\cite{Kulpa70} (see Lemma~\ref{l:Kulpa}). Thus the finite uniform coverings
satisfy the base condition of Lemma~\ref{l:UnifBasiscpov}.

         \begin{lem} \label{l:TotBound}
         	For every (Hausdorff) uniform space $(X,\cU)$ the system of all finite uniform coverings is a base of a (Hausdorff) uniformity $\cU_{fin} \subset \cU$ on $X$ such that:
         	a) $\cU_{fin}$ is the largest totally bounded uniformity which is coarser than $\cU$;  b) $top(\cU)=top(\cU_{fin})$; c) $\cU_{fin}$ is the weak uniformity generated by $\rm{Unif}_b((X,\cU),\R)$ --  all bounded uniformly continuous real valued functions $(X,\cU) \to \R$.
         \end{lem}

\begin{defin} \label{d:UnLind}
	By the \emph{uniform Lindel\"{o}f degree}\index[t]{uniform Lindel\"{o}f degree $l(\U)$} of $(X,{\U})$ we mean the minimal (infinite) cardinal $\kappa$
	such that for each entourage $\eps \in {\U}$ there exists an $\eps$-dense subset $A_{\eps} \subset X$ of cardinality $|A_{\eps}| \leq \kappa$.
	Notation: $l({\U})=\kappa$.
	We write $(X,\mathcal{U}) \in \mathbf{Unif}(\cdot, \kappa)$ whenever $l(\mathcal{U}) \leq \kappa$.
\end{defin}

This invariant is hereditary: $l(\U|_Y)\leq l(\U)$ for every uniform subspace $Y$ of $X$. For a uniformly discrete subset $Y$ we have $l(\U|_Y)=\max\{\aleph_0,|Y|\}$.

In  terms of coverings, $l({\cU}) \leq \kappa$ means that
every uniform covering $\eps \in \cU$ has a subcovering $\delta$ of cardinality $|\delta| \leq \kappa$. Equivalently, one may require that $\delta\in\cU$. The following lemma is a slightly modified version of a result from Isbell \cite{Isb}.

\begin{lem} \label{l:UnLindPre} \cite[p. 24]{Isb}
	For any (infinite) cardinal $\kappa$ the following properties are equivalent:
	\begin{enumerate}
		\item Every uniform covering $P\in\cU$ has a uniform refinement $Q\succ P$ of cardinality $|Q|\leq\kappa$.
		\item Every uniform cover $P \in \cU$ has a uniform subcovering $P_1 \in \cU$ such that  $|P_1| \leq \kappa$.
		\item Every uniform cover $P \in \cU$ has a subcovering $P_1$ such that $|P_1| \leq \kappa$.
		\item There is no uniformly discrete subspace $D$ of power $|D| > \kappa$.
	\end{enumerate}
\end{lem}
\begin{proof}
	(1) $\Rightarrow$ (2): for each member of $Q$ choose a member of $P$ containing it. The resulting subcover is uniform since it is coarser than $Q$. Clearly (2) implies (3).
	For (3) $\Rightarrow$ (4), let $D$ be uniformly discrete. Choose a symmetric entourage $V$ such that $V^2\cap(D\times D)\subseteq\Delta_D$. Each $V$-ball meets $D$ in at most one point. By (3) at most $\kappa$ such balls cover $X$, so $|D|\leq\kappa$.

	For (4) $\Rightarrow$ (1), let $P\in\cU$. By Remark \ref{r:Weil}.\ref{f:RefintoMetr}, there is a uniform map $f$ of $X$ onto a metric space $(M,d)$ such that the inverse images of the open unit balls refine $P$. Let $S$ be a maximal $1/4$-separated subset of $M$. Choosing one preimage of each $s\in S$ gives a uniformly discrete subset of $X$, hence $|S|\leq\kappa$. By maximality, every open $1/12$-ball in $M$ lies in some $B(s,1/3)$, $s\in S$. The inverse images of these $1/3$-balls therefore form the required uniform refinement.
\end{proof}

\begin{lem} \label{l:propLind} Let $(X,\cU)$ be a uniform space.
	\begin{enumerate}
		\item We may always choose a base $\mathcal{B}$ of ${\cU}$ such that
		$|\mathcal{B}| \leq w({\cU})$ and $|\delta| \leq l({\cU})$ for every $\delta \in \mathcal{B}$.
		\item $l({\cU}) \leq \min \{l(X),d(X),c(X)\}$ and $l(\mathcal{U}) \leq w(X) \leq w(\mathcal{U}) \cdot l(\mathcal{U})$,
		where $X=(X,top({\cU}))$.%
	\end{enumerate}
\end{lem}
\begin{proof}
	(1) Let $B$ be a base with $|B|\leq w(\cU)$. For every $P\in B$ choose a uniform refinement $P'\succ P$ with $|P'|\leq l(\cU)$. Then $B'=\{P':P\in B\}$ is a base and $|B'|\leq |B|$.

	(2) The interiors of the members of a uniform cover cover $X$, so Lemma \ref{l:UnLindPre}(3) gives $l(\cU)\leq l(X)$. A uniformly discrete set admits pairwise disjoint open neighborhoods of its points, giving $l(\cU)\leq c(X)\leq d(X)$ by part (4) of that lemma. Finally, the interiors of all members of the covers in the base from (1) form a topological base. This gives the upper bound for $w(X)$, and $l(\cU)\leq l(X)\leq w(X)$.
\end{proof}

\begin{remark} \label{r:St}
	The class $\mathbf{Unif}(\cdot, \kappa)$ is closed under arbitrary products, subspaces and
	uniformly continuous images. For a separated uniform space $(X,\mathcal{U})$, we have $l(\mathcal{U})\leq\kappa$ iff
	$(X,\mathcal{U})$ uniformly embeds into a product $\prod_{i\in I} X_i$ of metrizable uniform spaces $(X_i,\mathcal{U}_i)$
	with $w(X_i)=l(\mathcal{U}_i)\leq\kappa$ and $|I|\leq w(\mathcal{U})$. Indeed, choose one pseudometric as in Remark \ref{r:Weil}(3) for each basic entourage and take its metric quotient. The diagonal map induces $\mathcal{U}$ and separates points. For an arbitrary uniform space this construction embeds its associated Hausdorff uniform space (Remark \ref{l:KulpaAssUnif}).
\end{remark}

Note that $w(\mathcal{U}) =\lambda$, $l(\mathcal{U}) = \kappa$ exactly means that the (uniform) \emph{double weight}, in the sense of Kulpa \cite{Kulpa70}
is $dw(\mathcal{U})=(\lambda,\kappa)$.
Denote by $\mathbf{Unif}(\lambda,\kappa)$ the class of all uniform spaces with double weight $dw(X,\mathcal{U}) \leq (\lambda,\kappa)$.

\begin{remark} \label{l:KulpaAssUnif} \cite{Kulpa73} %
	(\textbf{Associated Hausdorff uniformity}) For every
	pseudometric $d$ on $X$ one can define a natural metric space
	$(X^*,d^*)$ defining $X^*$ as the quotient set $X / \Omega$ with
	respect to the equivalence relation $x \Omega y$ iff $d(x,y)=0$.
	Then $d^*$ is defined simply as $d^*([x],[y])=d(x,y)$. Analogously, if a
	uniform space $(X,\mathcal{U})$ is not necessarily separated, then the
	associated Hausdorff uniform space $(X^*,\mathcal{U}^*)$ is defined in a
	similar way, \cite[p.18]{RD}. More precisely, $X^*:=X/ \Omega$
	where $\Omega:=\cap\{\eps: \ \eps \in \mathcal{U}\}$ is always an
	equivalence relation on $X$. Denote by $h\colon X \to X^*, \ x \mapsto
	[x]$ the natural map. Now the following conditions are satisfied:

	\ben
	\item The family $\{(h\times h)(\eps)\}_{\eps \in \mathcal{U}}$ is a base
	of some \emph{Hausdorff} uniformity $\mathcal{U}^*$ on $X^*$;
	\item For every Hausdorff uniform space $(Y,\xi)$ and a uniform mapping $f\colon (X,\mathcal{U}) \to (Y,\xi)$ there exists a unique uniform map $q\colon (X^*,\mathcal{U}^*) \to (Y,\xi)$ such that $f=q \circ h$;

	\item $\eps \subset (h \times h)^{-1}(h \times h) (\eps) \subset \eps \circ \eps \circ \eps$
	\ \ for every $\eps \in \mathcal{U}$;

	\item  $\mathcal{U}$ is an \textbf{initial uniformity} on $X$ w.r.t. the map $h\colon X \to (X^*,\mathcal{U}^*)$;
	\item $w(\mathcal{U}^*)=w(\mathcal{U}), l(\mathcal{U}^*)=l(\mathcal{U}), \ \dim(\mathcal{U}^*)=\dim (\mathcal{U})$.

	\een
\end{remark}

\begin{remark} \label{r:Samuel}
	(\textbf{Samuel Compactification})\index[t]{Samuel Compactification} Now we recall the definition of
	{\it Samuel compactification} of a uniform space $(X,\mathcal{U})$.
	By Lemma \ref{l:TotBound} the induced uniform map $i_{fin}\colon (X,\mathcal{U}) \to (X,\mathcal{U}_{fin})$, $x
	\mapsto x$ is a homeomorphism.
	 We consider separately two cases:

	\bit \item [(a)] $\mathcal{U}$ is Hausdorff.

	The uniformity $\mathcal{U}_{fin}$
	is separated and hence the corresponding completion
	$$u_X\colon (X,\mathcal{U}_{fin})\to \widehat{(X,\mathcal{U}_{fin})}= (uX,\mathcal{U}_u)$$
	is a proper compactification of the topological space $(X,top(\mathcal{U}))$.
	The compactification $$u_X=u_{(X,\mathcal{U})}\colon X \to
	uX$$ is the well known \emph{Samuel compactification} (or,
	\emph{universal uniform compactification}) of $(X,\mathcal{U})$ (see
	\cite{Isb,Pachl-book}).

	\item [(b)] $\mathcal{U}$ is not Hausdorff.

	Then first we pass to the associated Hausdorff uniformity. That is
	consider the map $h\colon (X,\mathcal{U}) \to (X^*,\mathcal{U}^*)$. Now we can apply
	part (a). That is, consider the usual Samuel compactification of
	$(X^*,\mathcal{U}^*)$. The resulting composition map $u \circ h\colon (X,\mathcal{U})
	\to (uX^*,\mathcal{U}^*_u)$ is the Samuel compactification of $(X,\mathcal{U})$.
	\eit

	Clearly the uniformity $\mathcal{U}$ is Hausdorff if and only if
	the corresponding Samuel compactification
	$u\colon X \to uX$ is proper. In both cases (a) or (b)
	the corresponding algebra $\Acal_{u} =\rm{Unif}_b((X,\U),\R) \subset C(X)$ consists with all
	$\mathcal{U}$-uniformly continuous real valued bounded functions on $X$.
\end{remark}

\begin{lem} \label{f:gal}
	There is a natural order preserving bijection between continuous totally bounded uniformities on a topological space $X$ and equivalence classes of compactifications of $X$.
	The compactification map is injective iff the corresponding uniformity is separated. It is a proper compactification iff the uniformity is separated and compatible with the given topology of $X$.
\end{lem}

\begin{remark} \label{r:gal}
	To a compactification $\nu\colon X\to K$ (a continuous map with dense image in a compact Hausdorff space) we associate the pullback of the unique uniformity of $K$. Conversely, given a continuous totally bounded uniformity on $X$, take the completion of its associated Hausdorff uniform space, as in Remark \ref{r:Samuel}. These constructions are inverse up to equivalence (see \cite{Gal,AE,NW}).
\end{remark}

\begin{lem} \label{l:facts} Let $(X,\U)$ be a $T_2$-uniform space and
	$j \colon (X,\U) \to (\widehat{X}, \widehat{\U})$ its Hausdorff completion.
	Then $u_X\colon X \to uX$ and $u_{\widehat{X}} \circ j\colon X \to u\widehat{X}$
	(for $u_{\widehat{X}}\colon \widehat{X} \to u\widehat{X}$)
	are equivalent compactifications.
	More precisely, there exists a unique homeomorphism
	$j^u\colon uX \to u\widehat{X}$ such that $j^u \circ u_X=u_{\widehat{X}} \circ j$.
	In particular, the natural uniform map
	$\phi_X:=(j^u)^{-1} \circ u_{\widehat{X}}: \widehat{X} \to uX$
	is a topological embedding.
\end{lem}
\begin{proof} %
	Use the
	natural map $\textrm{Unif}_b(X,\R) \to
	\textrm{Unif}_b(\widehat{X},\R), \ f \mapsto \widehat{f}$  and
	observe that the same algebra $\textrm{Unif}_b(X,\R)$ correspond to
	the compactifications
	$$u_X\colon X \to uX \  \ \text{and} \ \ u_{\widehat{X}} \circ j\colon X \to u\widehat{X}$$
	 and hence these compactifications
	are equivalent.
\end{proof}

The map $\phi_X\colon\widehat X\to uX$ is a uniform embedding iff $X$ is totally bounded. Indeed, every uniform subspace of a compact space is totally bounded, and for a totally bounded $X$ the completion is its Samuel compactification. For the completion of a topological group as a subspace of its uniform compactification, see \cite{FS}.

\begin{defin} \label{d:univ}
	Let $\K \subset \mathbf{Unif}$ be a class of Hausdorff
	uniform spaces. Let us say that a uniform space $X$ is:

	(a) \emph{universal} in $\K$ if $X \in \K$ and $\forall$ \ $Y \in \K$ there exists a uniform embedding $Y \hookrightarrow X$.

	(b) \emph{co-universal} in $\K$ if $X \in \K$ and for every $Y \in \K$
	there exists a uniformly continuous onto map $f\colon X \to Y$ which is a quotient map of topological spaces.
\end{defin}

\begin{remark} \label{r:UnivUnifSp}
In this remark we consider Hausdorff uniform spaces. In \cite{Kulpa70} W. Kulpa proves that there exists a universal uniform
space with dimension $\leq n$ and $dw(\mathcal{U}) \leq
(\lambda,\kappa)$. Every isometrically universal separable metric
space (say, $C[0,1]$, or the \emph{Urysohn space $\mathbb{U}$}) provides an
example of a universal uniform space in the class
$\mathbf{Unif}(\aleph_0,\aleph_0)$.
I do not know whether there exists a
universal uniform space\openquestionindex{r:UnivUnifSp}{universal spaces in $\mathbf{Unif}(\aleph_0,\kappa)$}
in $\mathbf{Unif}(\lambda,\kappa)$. In fact,
it is enough to solve this question for
$\mathbf{Unif}(\aleph_0,\kappa)$. Indeed, if $(X,{\mathcal U})$ is
universal in
$\mathbf{Unif}(\aleph_0,\kappa)$ then the uniform space $X^{\lambda}$ is universal in $\mathbf{Unif}(\lambda,\kappa)$.
Indeed, by Remark \ref{r:St} each space in this class uniformly embeds in a product of at most $\lambda$ metrizable factors of weight $\leq\kappa$, each of which uniformly embeds in $X$. The product $X^\lambda$ itself belongs to $\mathbf{Unif}(\lambda,\kappa)$ since each basic entourage restricts only finitely many coordinates.
\end{remark}

For a topological group $G$ we have four natural uniformities:
\emph{right}, \emph{left}, \emph{two-sided} and \emph{lower} (or, \textit{Roelcke}).
Denote them respectively by $\mathcal{U}_R,\mathcal{U}_L, \mathcal{U}_{L \vee R},
\mathcal{U}_{L \wedge R}$\index[s]{$U_R$ right uniformity }. \index[s]{$U_L$ left uniformity} \index[s]{$U_{L \vee R}$ two-sided uniformity } \index[s]{$U_{L \wedge R}$ Roelcke uniformity}
\index[t]{right uniformity}\index[t]{Roelcke uniformity} \index[t]{two-sided uniformity}\index[t]{left uniformity}

Standard uniform base of these uniformities can be defined by the following families  $\{\tilde{U}\colon U \in N_e\}$  of entourages and coverings $\{P_{U}: U \in N_e\}$ (respectively):
\begin{itemize}
	\item [$(\mathcal{U}_R)$] \ \  $\tilde{U}:=\{(x,y) \in G^2: y \in Ux \}$ \ \ \ \ \ \ \ \  $P_{U}:=\{Ux: x \in G\}$.
	\item [($\mathcal{U}_L$)] \  \ $\tilde{U}:=\{(x,y) \in G^2: y \in xU \}$ \ \ \ \ \ \ \ \  $P_{U}:=\{xU: x \in G\}$.
	\item [$(\mathcal{U}_{L \vee R})$] \ \  $\tilde{U}:=\{(x,y) \in G^2: y \in Ux \cap xU \}$ \ $P_{U}:=\{Ux \cap xU: x \in G\}$.
	\item [$(\mathcal{U}_{L \wedge R})$] \ \  $\tilde{U}:=\{(x,y) \in G^2: y \in UxU \}$ \ \ \ \ \ \  $P_{U}:=\{UxU: x \in G\}$.
\end{itemize}

Note that
the weight of all these uniformities is equal to $\chi(G)$, the
\emph{topological character} of $G$. Also,
$l(\mathcal{U}_L)=l({\mathcal U}_R)=l({\mathcal U}_{L \vee R})$. This invariant,
the \emph{uniform Lindel\"{o}f degree} of $G,$ is denoted by \index[s]{$l^u(G)$}
$l^u(G)$. Always, $l({\mathcal U}_{L \wedge R}) \leq l^u(G)$.
Note that $l^u(G) \leq \kappa$ if and only if
$G$ is $\kappa$-\emph{bounded} in the sense of Guran \cite{Guran}
($\kappa$-\emph{narrow} in other terminology). That is, for every $U
\in N_e(G)$ there exists a subset $S \subset G$ such that $US=G$ and
$|S| \leq \kappa$.

$G$ is said to be \textit{Raikov complete} (or, sometimes, \textit{sup-complete}) if the two-sided uniformity of $G$ is complete.

\begin{lem} \label{l:UnLind}
	Let $G$ be a topological group.
	\ben
	\item $w(G)=\chi(G) \cdot l^u(G)$ and $dw(G,{\mathcal U}_{l \vee r}) = (\chi(G),l^u(G)) \leq (w(G),w(G))$.
	\item
	\rm{(I. Guran, see for example \cite[Theorem 5.1.10]{AT})} $l^u(G) \leq \kappa$ if and only if %
	$G$ can be embedded into a product $\prod_i G_i$ of topological groups $G_i$
	of topological weight $w(G_i) \leq \kappa$. For Hausdorff $G$ the groups $G_i$ may be chosen Hausdorff.
	\item \cite{DTk} (see also \cite[p. 292]{AT}) Let %
	$X \subset G$ topologically generate $G$. Consider the induced uniform subspace $(X,{\mathcal U}_X)$ where ${\mathcal U}_X={\mathcal U}_{l \vee r}|X$. Then $l^u(G) = l({\mathcal U}_X)$.
	\een
\end{lem}
For a non-Hausdorff group in (2), apply the Hausdorff case to $G/\overline{\{e\}}$ and add the identity homomorphism into $G$ with its indiscrete topology as one further coordinate.

Every uniform space $(X,\mathcal U)$ uniformly embeds into an abelian topological group $G$ such that
$w({\mathcal U})=\chi(G)$ and $l({\mathcal U}) = l^u(G)$
(i.e., $dw({\mathcal U})=dw(G,{\mathcal U}_{l \vee r})$).
For separated $X$ choose, by Remark \ref{r:St}, at most $w(\U)$ metric factors of density $\leq l(\U)$ inducing $\U$. We may take the metrics bounded. By the Arens--Eells theorem \cite{AE} (see Proposition \ref{l:AE}), each factor embeds isometrically into a normed space of density $\leq l(\U)$, taking the closed linear span of its image. The additive product group $G$ then satisfies $\chi(G)\leq w(\U)$ and $l^u(G)\leq l(\U)$, since a basic neighborhood restricts finitely many coordinates. The reverse inequalities follow by restriction to $X$.
For arbitrary $X$, apply this construction to its associated Hausdorff uniform space $X^*$. Adjoin to the product an indiscrete abelian group $H$ of cardinality $\geq |X|$ and use any injection $X\to H$ as the additional coordinate. By Remark \ref{l:KulpaAssUnif} the resulting map is a uniform embedding with the same cardinal bounds.

\begin{exer} \label{l:u-products}
	Let $(X,\cU)$ be a metrizable uniform subspace of $\prod_{i\in I} (Y_i,\cU_i)$. Then there exists a countable subset $J \subseteq I$ such that the natural uniform projection
	$$pr_J \colon (X,\cU) \to \prod_{j \in J} (Y_j,\cU_j), \ \ \ x:=(x_i)_{i \in I} \mapsto (x_j)_{j \in J}$$ is a uniform embedding.
\end{exer}

We provide also the following topological version.

\begin{lem} \label{l:t-products}
	Let $(X,\tau)$ be a separable metrizable topological subspace of the topological product $\prod_{i\in I} (Y_i,\tau_i)$ of Tychonoff spaces. Then there exists a countable subset $J \subseteq I$ such that the natural projection
	$$pr_J \colon (X,\tau) \to \prod_{j \in J} (Y_j,\tau_j), \ \ \ x:=(x_i)_{i \in I} \mapsto (x_j)_{j \in J}$$ is a topological  embedding.
\end{lem}
\begin{proof}
	Let $\{O_n:n\in\N\}$ be a countable base of $X$. Each $O_n$ is the union of traces on $X$ of basic open cylinders of the product. Since $O_n$ is Lindel\"of, countably many of these traces suffice. Let $J$ be the union, over all $n$, of the finite coordinate sets of the chosen cylinders. Then $J$ is countable, and every $O_n$ is the inverse image under $pr_J$ of an open set. Thus $pr_J$ induces the topology of $X$. Since $X$ is Hausdorff, $pr_J$ is injective and therefore is a topological embedding.
\end{proof}

\sk
\section{Some natural structures and actions}

\begin{example} \label{e:gr-unif}
For every topological group $G$ and its subgroup $H$ denote by
$$G/H:=\{[g]=gH: g \in G\}$$ the \textit{coset $G$-space}\index[t]{coset $G$-space} endowed with the quotient topology and the natural continuous left action $G~\times~G/H \to G/H$. Then the projection $q\colon G \to G/H, g \mapsto gH$ is a continuous open (uniform with respect to the right uniformities) $G$-map.  The
	following system of entourages
	$$
	\tilde{U}:=\{(xH,yH) \in G/H \times G/H: \ \
	x \in UyH \} \ \ \
	(U \in N_e(G))
	$$
	is a base of a topologically compatible uniformity $\mathcal{U}_R$ on the coset space
	$G/H$, the so-called \emph{right uniformity}\index[t]{right uniformity on the coset space}, \cite[Thm 5.21]{RD}.
\end{example}

Note that an analog of the left uniformity on $G/H$ is not topologically compatible, in general.

\sk
\textbf{Pointwise topology}\index[t]{pointwise topology}
\sk

\begin{defin} \label{d:p}
Let $Y$ be a topological space and $X$ be a set.
	Denote by $Y^X$ the set of all maps $f\colon X \to Y$.
The \textit{pointwise topology}\index[t]{pointwise topology} (or, \textit{point-open topology}) (notation $\tau_{p}$) on $Y^X$ is the topology having as the topological subbase all sets of the form
$$
[x,O]:=\{f \in Y^X: f(x) \in O\},
$$
where $x \in X$ and $O$ is open in $Y$.
It is just the product topology on $Y^X$. Another name is: \emph{point-open} topology.

\end{defin}

A \emph{net} (generalized sequence)
$f_i$ in $Y^X$ converges to $f \in Y^X$ iff the net $f_i(x)$ in $Y$ converges to $f(x)$ for each $x \in X$. This explains the term:
\textit{pointwise topology}.

If $(Y,\U)$ is a uniform space then $Y^X$ carries the \textit{pointwise uniformity}\index[t]{pointwise uniformity} $\U_p$ which induces the pointwise topology. That is, $top(\U_p)=\tau_p$. Recall that the following system
$$
\{[x,\eps]: x \in X, \eps \in \U\}, \ \text{where} \ [x,\eps]:=\{(f_1,f_2) \in (Y^X)^2: (f_1(x),f_2(x)) \in \eps\}
$$
of entourages on $Y^X$ is a uniform subbase of $\U_p$.

\begin{exer} \label{exer:p-top1} \ \cite[Theorem~2.2 and Corollary~2.3]{HindStr12}
	\ben
	\item For every topological space $X$ consider the semigroup $(X^X,\circ)$ of all selfmaps $f\colon X \to X$ \wrt the pointwise topology.
	Show that $X^X$ is a right topological semigroup.
	\item $C(X,X)$ is a semitopological subsemigroup of $X^X$.
	\item Prove that the left translation $l_f\colon X^X \to X^X$ is continuous if and only if $f \in C(X,X)$.
	Derive that if $X$ is $T_1$, then the right topological semigroup $X^X$ is semitopological iff $X$ is discrete. In this case $X^X$ is a topological monoid.
	\een
\end{exer}

\begin{ex} \label{exer:Theta(d)} %
	For every metric space $(M,d)$ denote by $\Theta(M,d)$ the semigroup of all
	{\it $d$-contractive maps} $f\colon M\to M$ (that is, $d(f(x),f(y))
	\leq d(x,y)$). Then

	\begin{itemize}
		\item [(a)] $\Theta(M,d)$ is a topological monoid with respect to the pointwise topology.
		\item [(b)] The subset $\Is (M) \subset \Theta(M,d)$ of all onto isometries is a topological group.
		\item [(c)] The evaluation map
		$\Theta(M,d) \times M \to M$ is a continuous action.
	\end{itemize}
\end{ex}

\sk
\begin{defin} \label{d:met-rep}
	A {\it representation of an action $(S,X)$ on a metric space} $(Y,d)$ is
	an equivariant pair
	$$
	(h, \alpha)\colon (S,X) \rightrightarrows (\Theta(Y,d), Y)
	$$
	where $h\colon S \to \Theta(Y,d)$ is a continuous homomorphism
	and $\a\colon X \to (Y,d)$ is a continuous map. Since $h$ is a monoid homomorphism, if $S=G$ is a group then $h(G) \subset \Is (Y)$.
\end{defin}

An action $S \times X \to X$ on a metric space $(X,d)$ is
\emph{contractive}
if every $s$-translation $\tilde{s}\colon X \to X$ belongs to
$\Theta(X,d)$. It defines a natural homomorphism $h\colon S \to \Theta(X,d)$.

\begin{exer} \label{r:simple} \
	If an action of $S$ on $(X,d)$ is contractive
	then show that the following conditions are
	equivalent:
	\bit
	\item [(i)] The action is jointly continuous.

	\item [(ii)] The action is separately continuous.

	\item [(iii)] The restriction $S \times Y \to X$ to some
	dense subspace $Y$ of $X$ is separately continuous.

	\item [(iv)] The natural homomorphism $h\colon S \to \Theta(X,d)$ is continuous.
	\eit

\end{exer}

\sk

Every continuous left action $\pi\colon S \times X \to X$ induces
the contractive right action
$$C(X)\times S \to C(X), \ \ \ (fs)(x)=f(sx)$$
 and
 the co-homomorphism $h_{\pi}\colon S \to \Theta(C(X))$. While the
translations are continuous, the orbit maps ${\tilde f}\colon S \to
C(X)$ are not necessarily norm (even weakly) continuous and
require additional assumptions for their continuity (see
Definition \ref{d:ruc}).

\sk
\textbf{compact-open topology}\index[t]{compact-open topology}

\sk
\begin{defin} \label{d:co}
	Let $C(X,Y)$\index[s]{$C(X,Y)$} be the set of all continuous functions $f\colon X \to Y$.
	The \textit{compact-open topology}\index[t]{compact-open topology} (notation $\tau_{c}$ and $C_c(X,Y)$) on $C(X,Y)$ is the topology having as the topological subbase  all sets of the form
	$$
	[K,O]:=\{f \in C(X,Y): f(K) \subset O\}.
	$$
	where $K$ is a compact subset of $X$ and $O$ is open in $Y$.

	If $(Y,\U)$ is a uniform space then the uniformity $\U_c$ of compact convergence on $C(X,Y)$ is generated by the following uniform subbase
	$$
	\{[K,\eps]\}, \ \text{where} \ [K,\eps]:=\{(f_1,f_2) \in C(X,Y)^2: (f_1(x),f_2(x)) \in \eps \forall x \in K\}
	$$
	where $K$ is a compact subset of $X$ and $\eps \in \U$. Then $top(\U_c)=\tau_c$.
\end{defin}

\begin{exer} \label{exer:co}
	Let $G$ be a topological group and $X$ be a Tychonoff space. Then
	$$G \times C_c(G,X) \to C_c(G,X), \ \text{where} \ (gf)(t):=f(tg)$$ is a separately continuous action. If $G$ is locally compact then this action is continuous.
\end{exer}

\begin{exer} \label{e:co}
	Let $Y$ be a compact space. Show the following.
	\ben
	\item
	The semigroup $C(Y,Y)$ endowed with the compact-open topology is a topological monoid.
	\item
	The subset $H(Y)$ in $C(Y,Y)$ of all
	homeomorphisms $Y \to Y$ is a topological group.
	\item For every subsemigroup $S\subseteq C(Y,Y)$ the evaluation map
	$S\times Y\to Y$, $(s,y)\mapsto s(y)$, is jointly continuous.
	It is an action if $S$ has no identity or its identity is $\mathrm{id}_Y$.
	\item If evaluation is jointly continuous for a topology $\tau_0$ on $S$, then $\tau_c|_S\subseteq\tau_0$ (minimality).
	\een
\end{exer}

\sk

\begin{exer} Let $X$ be a locally compact group and
	$G=\Aut(X)$ be the group of all topological automorphisms endowed with the Birkhoff topology (see \cite{HR} or \cite[p. 260]{DPS}).
	This is the (Hausdorff) group topology $\tau_B$ having as a local base at the identity $id_X$
	the sets of the form
$$U_{K,O}:=\{f \in \Aut(X): f(x) \in Ox \ \text{and} \ f^{-1}(x) \in Ox \ \forall x \in K\}$$
where $K$ is a compact subset in $X$ and $O$ is a neighborhood of $e$ in $X$.
	 Then
	\begin{itemize}
		\item [(a)] $\Aut(X)$ is a topological group;
		\item [(b)] The evaluation map
		$\Aut(X) \times X \to X$ is a continuous action.
		\item [(c)] (minimality property) For every Hausdorff group topology $\tau$ on $\Aut(X)$ which satisfy (b) we have $\tau_B \subseteq \tau$.
	\end{itemize}
\end{exer}

\sk
\textbf{Uniformity of uniform convergence}
\sk
\begin{defin} \label{d:unif-conv}
	If $(Y,\U)$ is a uniform space then the uniformity $\U_{sup}$ of
	\textit{uniform convergence}\index[t]{uniformity of uniform convergence} on $C(X,Y)$ is generated by the following uniform base
	$$
	\{[X,\eps]\}, \ \text{where} \ [X,\eps]:=\{(f_1,f_2) \in C(X,Y)^2: (f_1(x),f_2(x)) \in \eps \forall x \in X\}
	$$
	where $\eps \in \U$.
\end{defin}

Let $\{\rho_i: i \in \Gamma\}$ be a system of bounded pseudometrics which generates $\U$. Then
the system $\{\rho^*_i: i \in \Gamma\}$ generates $\U_{sup}$ where
$$
\rho^*_i(f_1,f_2):=\sup_{x \in X} \{\rho_i(f_1(x),f_2(x))\}.
$$

If $X$ is compact then $\U_{sup}=\U_c$.

\begin{exer} \label{exer:Unif}
	Let $(Y,\U)$ be a uniform space. Then
	\begin{enumerate}
		\item $\textrm{Unif}(Y,Y)$ with the corresponding topology
		$top(\U_{\sup})$ is a topological monoid.
		\item For every subsemigroup $S\subseteq\textrm{Unif}(Y,Y)$, evaluation $S\times Y\to Y$ is jointly continuous.
	\end{enumerate}
\end{exer}

\begin{defin} \label{d:Unif-rep}
	A {\it representation of an action $(S,X)$ on a uniform space} $(Y,\U)$ is
	an equivariant pair
	$$
	(h, \alpha)\colon (S,X) \rightrightarrows (\textrm{Unif}(Y,Y), Y)
	$$
	where $h\colon S \to \textrm{Unif}(Y,Y)$ is a continuous homomorphism
	and $\a\colon X \to (Y,top(\U))$ is a continuous map (cf. Definition
	\ref{d:equiun}).
	If $S=G$ is a group then $h(G) \subset \Aut(Y,\U)$.

\end{defin}

Not every Tychonoff $G$-space $X$ %
admits a proper (i.e., where $\a$ is a topological embedding) uniform representation.

\sk
\subsection{Actions on Banach spaces}
\label{s:sbsOnBan}

Let $X$ and $Y$ be  normed spaces. Then $L(X,Y)$ (in
particular, the dual $X^*:=L(X,\R$)) is the set of all continuous linear
operators from $X$ to $Y$. If $X=Y$ then we prefer to write $L(X)$.
$L(X,Y)$ is a  normed space wrt the usual operator
norm
$
||f||:=sup \{ |f(x)|: \ x \in B_X\}
$.
There are two additional important locally
convex topologies on $L(X,Y)$.

The \emph{strong operator topology}\index[t]{strong operator topology} (SOT) is the weakest topology of
$L(X,Y)$ relative to which the mapping
$L(X,Y) \to Y, \  f \mapsto f(x)$
is norm continuous for each $x \in X$.
It is just the pointwise (product) topology
which comes from $Y^X$. A net $f_i$ in $L(X,Y)$ converges to $f$
iff $f_i(x)$ converges wrt the norm to $f(x)$ in $Y$ for each $x
\in X$. Similarly can be defined \textit{strong operator uniformity} (SOU) on $L(X,Y)$.

The \emph{weak operator topology}\index[t]{weak operator topology} (WOT) is the weakest topology of
$L(X,Y)$
 relative to which the mapping
$L(X,Y) \to Y, \  f \mapsto f(x)$
is \textit{weak} continuous for each $x \in X$. Equivalently, if
the mapping
$L(X,Y) \to \R, \  f \mapsto \psi(f(x))$
is continuous for each $x \in X$ and $\psi \in Y^*$.
It is the pointwise topology which comes from $Y_w^X$, where $Y_w$ means the
space $Y$ endowed with the weak topology. A net $f_i$ in $L(X,Y)$
converges to $f$ iff $f_i(x)$ converges wrt the weak topology to
$f(x)$ in $Y$ for each $x \in X$. Precisely this means that
$\psi(f_i(x))$ converges to $\psi(f(x))$ for every $x \in X$ and
every $\psi \in Y^*$.

Let $V$ be a normed space. The closed unit ball of $V$ we denote
by $B_V$ or $B(V)$.
Denote by $\Theta(V)$\index[s]{$\Theta(V)$} the set of all contractive linear operators
of $V$ into itself. That is,
$$\Theta(V)=\{\sigma \in L(V):  ||\sigma|| \leq 1 \}.$$
Of course, $\Theta(V)=B_{L(V)}$. Denote by $\Is (V)$ the group of all onto linear isometries $V \to V$. It is just the group of all invertible elements in the monoid $\Theta(V)$.

Sometimes we use the subscripts ``s'', ``w'' and ``w$^*$'' %
for indicating SOT, WOT and weak-star topologies, respectively.

\begin{exer} \label{exer-Theta-w}  Let $(V, ||\cdot||)$ be a normed space.
\ben
\item $\Theta(V)_s$ is a topological semigroup and $\Is(V)_s$ is a topological group.
On $\Is(V)$ the strong operator uniformity, generated by the orbit maps into $(V,\|\cdot\|)$,
is the left uniformity $\mathcal{U}_L$.
\item $L(V)_w$ and $\Theta(V)_w$ are semitopological monoids.
\item Show that the monoid $\Theta(V)_w$ is not topological for the Hilbert space $V:=l_2$.

\item The actions of $\Theta(V)_w$ on $B(V)_w$ and of $\Theta(V)^{op}_w$ on $B(V^*)_{w^*}$ are separately continuous.
\item
The induced dual action $\Theta(V)^{op}_s \times B(V^*)_{w^*} \to B(V^*)_{w^*}$ on the weak-star compact unit ball
$B(V^*)$ is jointly continuous (see Lemma \ref{l:opp}).
\een
\end{exer}

\begin{remark}
	We show below that WOT=SOT on $\Is(V)$ for every reflexive Banach space $V$ (and even for a larger class of Banach spaces (PCP)).

	It is well known (de Leeuw-Glicksberg) that $\Theta(V)_w$ is a compact (semitopological) semigroup for every reflexive $V$.
	One may show that this property characterizes the reflexivity (Lemma \ref{l:refl}).
\end{remark}

	Let $A$ be a unital normed algebra with $\|1_A\|=1$. Then $A$ is a topological monoid under multiplication,
and its closed unit ball $B_A$ is a topological submonoid.
In particular, for every normed space $V$ the monoids $L(V)$ and
$B_{L(V)}$ of all bounded and, respectively, of all contractive
linear operators $V \to V$ are topological monoids endowed with
the norm topology. Observe that $B_{L(V)}$ and $\Theta(V)$ {\it
	algebraically} are the same monoids.

\sk

If $j\colon V \hookrightarrow \widehat{V}$ is the completion of a
normed space $V$ then we have the following canonical equivariant
inclusion of monoidal actions
$$
(\Theta(V),V) \rightrightarrows (\Theta(\widehat{V}),
\widehat{V}).
$$

For every normed space $V$ the usual adjoint map
$$adj\colon L(V) \to L(V^*), \ \ \phi \mapsto \phi^*$$ is an injective co-homomorphism
of monoids.

The following two lemmas are very useful. For some closely
related results see \cite{Usp-86}, \cite[Ch. 5]{Akin} and
\cite[Fact 2.2]{Me-FRepres03}.

\begin{lem} \label{l:opp}
For every normed space $V$
consider the weak-star compact unit ball $B_{V^*}$ in the dual Banach space $V^*$, the monoid $C(B_{V^*},B_{V^*})$ with the topology of uniform convergence and the monoid $\Theta(V)^{op}$ with the strong operator topology. Then
the injective map $$\gamma\colon
\Theta(V)^{op} \hookrightarrow C(B_{V^*},B_{V^*})$$ induced by the adjoint
map $adj\colon L(V) \to L(V^*)$, is a topological (even uniform) monoid
embedding.
In particular,
$$
\Theta(V)^{op} \times B_{V^*} \to B_{V^*}
$$
is a jointly continuous monoidal action of $\Theta(V)^{op}$ on the
compact space $B_{V^*}$.
\end{lem}
\begin{proof}
The strong uniformity on $\Theta (V)$ is generated by the family $\{p_v\colon v \in V\}$
of pseudometrics, where $p_v(s,t)=||sv-tv||$. On
the other hand the family of pseudometrics $\{q_v: v \in
V\}$,where $$q_v(s,t)=\sup\{|(fs)(v)-(ft)(v)|: \ f\in B_{V^*}\}$$
generates the natural uniformity inherited from $C(B_{V^*},B_{V^*})$. Now
observe that $p_v(s,t)=q_v(s,t)$ by the Hahn-Banach theorem. This
proves that $\gamma$ is a uniform (and hence, also, topological)
embedding.
\end{proof}

\begin{cor} \label{c:DualGroupAction}
	 The dual action $G \times B_{V^*} \to B_{V^*}$ is continuous for every topological subgroup $G \subseteq \Is(V)$ and every normed space $V$.
\end{cor}

\begin{lem} \label{Teleman}
Let $V$ be a Banach space. Suppose that $\pi\colon  V \times S \to V$ is
a right action of a topologized semigroup $S$ by linear
contractive operators. The following are equivalent: \bit
\item [(i)]
The co-homomorphism $h\colon  S \to \Theta(V), \ h(s)(v):=vs$ is
strongly continuous.
\item [(ii)]
 The induced affine action $S \times B_{V^*} \to B_{V^*}, \ (s\psi)(v):=\psi(vs)$ on the weak
star compact ball $B_{V^*}$ is jointly continuous.
\item [(iii)] For every weak-star compact $S$-invariant subset $K$ of $V^*$
 the induced action $S \times K \to K$ %
 is jointly continuous.
\eit
\end{lem}
\begin{proof} (i) $\Rightarrow$ (ii): Let $h\colon  S \to \Theta(V)$
be a strongly continuous co-homomorphism. Then by Lemma
\ref{l:opp} the composition $\gamma \circ h\colon  S \to C(B_{V^*},B_{V^*})$ is
a continuous homomorphism. This yields (ii).

(i) $\Leftarrow$ (ii): Since the action $S \times B_{V^*} \to B_{V^*}$ is
continuous and $B_{V^*}$ is compact the homomorphism $S \to
C(B_{V^*},B_{V^*}), \ s \mapsto \breve{s}=\gamma(h(s))$ is continuous.
Again by Lemma \ref{l:opp} we get that the co-homomorphism $h\colon  S
\to \Theta(V)$ is strongly continuous.

(ii) $\Leftrightarrow$ (iii): Since $K$ is bounded it is a subset of $c B_{V^*}$ for some constant $c >0$. The weak-star homeomorphic map $B_{V^*} \to c B_{V^*}, x \mapsto cx$ is an $S$-map.
\end{proof}

\sk
\section{Compactifications}

Here we discuss how the classical Gelfand-Naimark 1-1
correspondence between Banach unital subalgebras of $C(X)$ and the compactifications of $X$ can be extended to the category of
$S$-spaces.
This theory is well known for topological group actions (see, for
example, J. de Vries \cite{Vr-can75,Vr-Embed77}). One can easily
extend it to the case of semigroup actions (Ball and Hagler
\cite{BH96}). Separately continuous compactifications are closely
related
to the theory of right topological compactifications
and LMC-functions. %

First we recall some classical facts about
compactifications. A compactification of $X$ is a pair $(Y,\nu)$
where $Y$ is a compact (Hausdorff) space and $\nu \colon X \to Y$ is a continuous
map with a dense range. If $\nu$ is a topological embedding then
the compactification is said to be \emph{proper}.

We say that $\nu_1\colon X\to Y_1$ dominates $\nu_2\colon X\to Y_2$,
or that $\nu_2$ is a factor of $\nu_1$, if $\nu_2=q\circ\nu_1$ for some
continuous $q\colon Y_1\to Y_2$. We write $(\nu_2,Y_2)\preceq(\nu_1,Y_1)$.
The map $q$ is unique by density. If it is a homeomorphism, the compactifications
are equivalent, written $(\nu_2,Y_2)\simeq(\nu_1,Y_1)$.
Domination is a preorder. If each compactification dominates the other,
the two factor maps are inverse by uniqueness. Thus we obtain the partially
ordered set $(\mathcal C(X),\leq)$ of compactifications of $X$ up to equivalence.

Denote by $C(X)$ the Banach algebra of bounded continuous real valued
functions on $X$ with the supremum norm.
Every compactification $\nu\colon X\to Y$ induces an isometric embedding
$j_\nu\colon C(Y)\to C(X)$, $\phi\mapsto\phi\circ\nu$, since $\nu(X)$ is dense in $Y$.
Write $\Acal_\nu:=j_\nu(C(Y))$. This is a closed unital subalgebra of $C(X)$.

\begin{fact} \emph{(Gelfand-Kolmogoroff \cite{GK}), \cite[Appendix D]{Vr-bookDS93}}
	\label{GRS}
The assignment $\nu\mapsto\Acal_\nu$ gives an order preserving bijection
between $\mathcal C(X)$ and the closed unital subalgebras of $C(X)$.
More precisely, $(\nu_2,Y_2)\preceq(\nu_1,Y_1)$ iff $\Acal_{\nu_2}\subseteq\Acal_{\nu_1}$.
In particular, $C(X)$ determines the greatest compactification,
the Stone--{\accent20 C}ech compactification $\beta\colon X\to\beta X$.
\end{fact}
\begin{proof}
For a family $F\subseteq C(X)$ put
\[
 \nu_F\colon X\to\R^F,\qquad \nu_F(x)=(f(x))_{f\in F},
 \qquad Y:=\overline{\nu_F(X)}.
\]
Since each $f\in F$ is bounded, $Y$ is compact. The coordinate functions
separate points of $Y$, so by the Stone--Weierstrass theorem they generate
$C(Y)$ as a closed unital algebra. Applying $j_{\nu_F}$ gives
$\Acal_{\nu_F}=\lan F\ran$.

Taking $F=\Acal$ for a closed unital subalgebra gives the
\emph{canonical $\Acal$-compactification}
$\a_{\Acal}\colon X\to X^{\Acal}$ defined by the \emph{Gelfand transform} $\a_{\Acal}(x)=\delta_x$, where $\delta_x(f)=f(x)$.
Here $X^{\Acal}$ is the Gelfand space (or \emph{spectrum}) of $\Acal$,
the space $MM(\Acal)$ of multiplicative means \cite{BJM} in the weak-star
topology of $B_{\Acal^*}$. Indeed, the pointwise limits of evaluations are
multiplicative means. If a multiplicative mean $\chi$ were outside their closure,
then for some $f_1,\ldots,f_n\in\Acal$ the function
$h=\sum_{i=1}^n(f_i-\chi(f_i)\mathbf 1)^2$ would be bounded away from zero on $X$.
By polynomial approximation $1/h\in\Acal$, contradicting $\chi(h)=0$.

Conversely, for $\nu\colon X\to K$ the map
$y\mapsto(\phi(y))_{\phi\in C(K)}$ embeds $K$ in $\R^{C(K)}$.
Identifying $C(K)$ with $\Acal_\nu$ by $j_\nu$, we recover $\nu$ up to equivalence.
Inclusion of algebras gives the factor map by restriction of coordinates,
and a factor map gives inclusion by pullback.
\end{proof}

The map $\nu_F$ is proper iff $\lan F\ran$ separates points and separates
points from closed sets. Indeed, $Y$ is compact Hausdorff and the topology
induced by $\nu_F$ is the initial topology generated by $\lan F\ran$.

For every compact space $K$ we have a topological embedding (Gelfand representation)
$$\delta\colon K \hookrightarrow C(K)^*, x \mapsto \delta_x.$$
Its image $\delta(K)$ affinely generates
$P(K)$ (i.e. $\overline{co}^{w^*}(\delta(K)) = P(K)$), where
$$P(K):=\{\U \in C(K)^*: \ \|\U\|=\U(\textbf{1})=1\}$$
the weak-star compact set of all \emph{probability measures} on $K$. We have $K:=\delta(K) \subset P(K) \subset B_{C(K)^*}$.

\sk

\begin{exer} \label{r:domin}
	If $\nu_1\colon X \to Y_1$ and $\nu_2\colon X \to Y_2$ are two
	compactifications such that $\nu_2$ dominates $\nu_1$ (that is,
	$\nu_1= q \circ \nu_2$ for some (uniquely defined) continuous map
	$q\colon Y_2 \to Y_1$). %
	If in addition, $\nu_1$ and $\nu_2$ are $S$-equivariant
	maps and all $s$-translations on $X$, $Y_1$ and $Y_2$ are
	continuous then $q$ is also $S$-equivariant.
	Furthermore, if the action on \(Y_2\) is jointly continuous (respectively, separately continuous), then the action on \(Y_1\) is jointly continuous (respectively, separately continuous).

	Suppose that, for $i=1,2$, $Y_i$ is a right topological semigroup
	and $\nu_i\colon X\to Y_i$ is a semigroup homomorphism with
	$\nu_i(X)\subseteq\Lambda(Y_i)$. Then $q$ is a semigroup homomorphism.

\end{exer}

\begin{defin} \label{d:comp}
	Let $X$ be an $S$-space. \ben
	\item
	A {\it semitopological $S$-compactification} of $X$ is a
	continuous $S$-map $\alpha\colon X \to Y$  with a dense range
	into a compact $S$-space $Y$ with a separately continuous action.
	\item
	Let $M \subset S$. We say that a semitopological
	$S$-compactification $\a\colon X \to Y$ is $M$-{\it topological} if the
	action $S \times Y \to Y$ is continuous at every $(m,y) \in M
	\times Y$. If $M=S$ then we say {\it topological
		$S$-compactification}, or simply, \textit{$S$-compactification}.
	In particular, for a topological group $G$ a
	\emph{$G$-compactification} of a $G$-space $X$ is a continuous
	$G$-map $\nu\colon X\to Y$ with dense range in a
	$G$-flow $Y$. It is \emph{proper}
	if $\nu$ is a topological embedding. By Exercise~\ref{r:domin},
	every equivalence between two such compactifications is a $G$-map.
	\item
	An $S$-space $X$ is said to be {\it compactifiable (semi-compactifiable)}\index[t]{compactifiable action}
	if there exists a {\it proper} topological (resp.: semitopological)
	$S$-compactification $X \hookrightarrow Y$.
	Sometimes we say that $X$ is \emph{$S$-Tychonoff}\index[t]{$G$-Tychonoff, $S$-Tychonoff} instead of \emph{$S$-compactifiable}.
	Equivalently, if $X$ is an $S$-subspace of a compact $S$-space with a jointly continuous action.

	\item
	A topological
	semigroup $S$ is {\it compactifiable (semi-compactifiable)} if the
	left regular action $(S,S)$ is compactifiable (resp.:
	semi-compactifiable). The more appropriate name would be \textit{left compactifiable}. If we take the similar definition but for right action of $S$ on itself, then we get the definition of \textit{right compactifiability}.

	\een
\end{defin}

A topological space $X$ is Tychonoff %
	iff $X$ is a subspace of a compact Hausdorff space. This justifies the name \emph{$S$-Tychonoff.}

	\begin{remark} \label{r:comp} \
	\ben
	\item %
	\cite{La-additional} Let $G$ be a {\accent20 C}ech-complete semitopological group.
	Then every separately continuous action of $G$ on a compact space is jointly continuous.
	\item Let $S$ be a semitopological monoid which is a \emph{Namioka space}.
	By Lawson~\cite[Corollary~5]{La-additional}, every separately continuous
	monoidal action $S\times Y\to Y$ on a compact space $Y$ is jointly
	continuous at every point of $\{e\}\times Y$.
	Hence every semitopological $S$-compactification $\a\colon X\to Y$
	is $\{e\}$-topological, or equivalently, $H(e)$-topological, where
	$H(e)$ is the group of invertible elements of $S$.
	\een
\end{remark}

One of the standard examples of a proper compactification is the so-called \emph{1-point compactification} $\nu\colon X \hookrightarrow X_{\infty}:=X \cup \{\infty\}$ defined for every locally compact non-compact
Hausdorff space $(X,\tau)$. The corresponding topology of $X_{\infty}$ is: $$\tau_{\infty}:=\tau \cup \{X_{\infty} \setminus K:  \ \   K \ \text{is compact in} \ X \}.$$
This is the \textit{least compactification} in the preordered set of all proper compactifications of $X$.

\begin{exer} \label{exer:1p} \
	Let $(G,\cdot, \tau)$ be a locally compact non-compact Hausdorff topological group.
	Denote by $S:=G \cup \{\infty\}$ the 1-point compactification of $G$ with \(s\infty=\infty s=\infty\) for every \(s\in S\).
	Show that $(S,\cdot,\tau_{\infty})$
	is a semitopological but not topological semigroup.
\end{exer}

\begin{exer} \label{exer:GintoCompSem}
	If $S$ is a compact %
	topological semigroup and if $G$ is a subgroup of $S$ then $cl(G)$ is a (compact) topological group.
	For the classical theory of compact topological semigroups see
	K.H.~Hofmann and P.S.~Mostert~\cite{HofMost}.
\end{exer}

\begin{exer} \label{ex:lc-subgroup}
	Every locally compact topological group %
	is closed in every Hausdorff topological group.
\end{exer}

\begin{cor} Let $G$ be a locally compact Hausdorff group. Then
	\ben
	\item $G$ is embedded into a compact topological semigroup iff $G$ is compact.
	\item $G$ is embedded into a compact semitopological semigroup.
	\een
\end{cor}

For instance, neither $\Z$ nor $\R$ embeds into a compact group,
in particular into any finite dimensional orthogonal group $O_n(\R)$.

\begin{fact} Let $G$ be a topological group.
	TFAE
	\ben
	\item $G$ can be embedded into a compact topological semigroup.
	\item $G$ can be embedded into a compact group
	(i.e., the Bohr compactification $b\colon G \to bG$ is an embedding).
	\item $G$ is embedded into a product of finite dimensional orthogonal groups $O_n(\R)$.
	\een
\end{fact}

(1) and (2) are equivalent by Exercise~\ref{exer:GintoCompSem},
and (2) and (3) by the Peter--Weyl theorem.

\begin{thm} \rm{\label{Ellis}} (Ellis theorem \cite{EllisThm})\index[t]{Ellis theorem}
	Every (locally) compact semitopological \underline{group} is a topological group.
\end{thm}

\sk

\begin{defin} \label{d:semcomp} Let $S$ be a semitopological semigroup.
	\ben
	\item \cite[p. 105]{BJM}
	A {\it right topological semigroup compactification}\index{compactification!semigroup}\index{compactification!right topological} (rtsc) of $S$ is a pair $(\g,T)$ such
	that $T$ is a compact right topological semigroup and $\gamma$ is
	a continuous semigroup homomorphism from $S$ into $T$, where $\gamma(S)$ is
	dense in $T$ and the left translation $\lambda_s\colon  T \to T, \
	x\mapsto \gamma(s)x$ is continuous for every $s \in S$, that is,
	$\gamma(S) \subset \Lambda(T)$.

The \emph{associated action} $\pi_\gamma\colon S\times T\to T$,
$(s,x)\mapsto\gamma(s)x=\lambda_s(x)$, is separately continuous.

	\item  \cite[p. 101]{Ru} A \emph{dynamical right topological
		semigroup compactification} of $S$
	is a right topological semigroup compactification $(\g,T)$ in the sense of (1)
	such that, in addition, $\gamma$ is a jointly continuous $S$-compactification, i.e.,
	the action $\pi_{\gamma}\colon  S \times T \to T$ is jointly continuous.
	For the relation between flows and semigroup compactifications
	see also J.D.~Lawson~\cite{La}.

	\een
\end{defin}

If $S$ is a monoid with identity $e$, then $\g(e)$ is the identity of $T$ by density
and continuity of the two translations by $\g(e)$.

Lawson's theorem (Remark~\ref{r:comp}(1)) gives the following.

\begin{thm} \label{p:r=d}
	Let $G$ be a {\accent20 C}ech-complete semitopological group.
	Then $\gamma\colon G\to T$ is a right
	topological semigroup compactification of $G$ if and only if
	$\gamma$ is a dynamical right topological
	semigroup compactification of $G$.
\end{thm}

A typical example of rtsc for $S$ is the enveloping semigroup $E(X)$ of a compact dynamical $S$-system $X$
together with the natural map (Ellis compactification) $j\colon  S \to E(X)$, Section \ref{s:EnvSem}. %

\begin{exer} \label{ex:Ellis-Numakura} (Ellis--Numakura's Lemma)
	Every nonempty compact right topological semigroup has at least one idempotent.
\end{exer}

\begin{exer}\label{ex:circle-infinity} \emph{(A circle at infinity)}
Let $\T=\R/\Z$ and fix an irrational number $\a$. Consider the homomorphism
\[
j\colon\Z\to\Z_\infty\times\T,\qquad n\mapsto(n,n\a),
\]
where $\Z_\infty$ is the semigroup of Exercise~\ref{exer:1p}.
Put $K=\overline{j(\Z)}$ and $p_t=(\infty,t)$ for $t\in\T$.
\ben
\item Show that $K$ is a compact metrizable semitopological monoid and that
$K\setminus j(\Z)=\{p_t:t\in\T\}$ is both a compact group and an ideal of $K$.
Find all idempotents of $K$.
\item Determine all points of joint continuity of multiplication on $K$.
Show that its points of discontinuity are dense in the square of the
remainder, although multiplication restricted to the remainder is jointly continuous.
\item Let $U$ be the bilateral shift on $\ell_2(\Z)$ and let $R_t$ be
the rotation of $\R^2$ through the angle $2\pi t$. Put
$H=\ell_2(\Z)\oplus\R^2$ and $T=U\oplus R_\a\in\Is(H)$.
Show that $j(n)\mapsto T^n$ extends to a topological isomorphism of $K$
onto the weak operator closure of $\{T^n:n\in\Z\}$ in $\Theta(H)_w$.
Compare Example~\ref{e:1point}.
\een
\end{exer}

\section*{Notes to Chapter~\thechapter}

A fundamental result of R.~Ellis~\cite{EllisThm} (Theorem~\ref{Ellis})
gives, from separate continuity of multiplication in a locally compact
Hausdorff group, both joint continuity of multiplication and continuity
of inversion. For a generalization of the compact case see
Theorem~\ref{gen-Ellis}.

For actions, the role of invertibility is particularly clear in Lawson's
theorem (Remark~\ref{r:comp}). Indeed, suppose that a separately continuous
monoidal action $S\times Y\to Y$ is jointly continuous at every point of
$\{e\}\times Y$. If $a\in H(e)$, $s_i\to a$ and $y_i\to y$, then
$a^{-1}s_i\to e$ and
$s_i y_i=a((a^{-1}s_i)y_i)\to ay$.
Thus (1) follows from (2), since every {\accent20 C}ech-complete space
(in particular, every locally compact Hausdorff or completely metrizable
space) is a Namioka space~\cite[Theorem~1.2]{Na-jct}. See also
\cite{La-points,Helmer81} and \cite[Theorem~1.4.2]{BJM}.

For the additive monoid $([0,\infty),+)$ the only invertible element is
$0$. Nevertheless, by a theorem of Dorroh~\cite[Theorem~2.2]{Do}, every
separately continuous monoidal action of $([0,\infty),+)$ on a locally
compact Hausdorff space is jointly continuous.

For a subgroup $G$ of a compact semitopological monoid $S$, the identity
of $G$ need not be the identity of $S$. The Ellis--Lawson theorem
(Theorem~\ref{f:Lawson}) gives joint continuity of the restriction to
$G\times X$ of every separately continuous action $S\times X\to X$ on
a compact space $X$. The distinction between joint continuity of this
restriction and joint continuity of the original action at the points
of $G\times X$ is essential.

\chapter{Equivariant compactifications and Banach representations}\label{ch:equi-repr}
\section{Banach representations of actions}

\sk
An algebraic \emph{representation} of a semigroup $S$ (with identity element $e$) on a normed space $V$
is a co-homomorphism (anti-homomorphism) $h\colon  S \to \Theta(V)$, where
$\Theta(V):=\{T \in L(V): \ ||T|| \leq 1\}$,
with $h(e)=id_V$.
This is equivalent to the requirement that
$h\colon  S \to \Theta(V)^{op}$ be a monoid homomorphism, where $\Theta(V)^{op}$
is the opposite semigroup of $\Theta(V)$.
If $S=G$ is a group then $h(G) \subset \Is(V)$, where
$\Is(V)$ is the group of all linear isometries from $V$ onto $V$.

Since $\Theta(V)^{op}$ acts from the right on $V$
and from the left on $V^*$
we sometimes write $vs$ for $h(s)(v)$ and $s \varphi$ for $h(s)^* (\varphi)$, where $h(s)^*\colon  V^* \to V^*$ is the adjoint of $h(s) \colon  V \to V$.
Then $\langle vs, \varphi \rangle=\langle v, s\varphi  \rangle$. In this way we get the \emph{dual action} (induced by $h$)
$$S \times V^* \to V^*, \ (s \varphi)(v):=\varphi(vs)= \langle vs, \varphi \rangle.$$

When \(T\) denotes the operator of a right translation on \(V\), we also write \(T\varphi\) for its induced action on \(V^*\), so that \((T\varphi)(v)=\varphi(T(v))\).
Now we define one of our key concepts.
\begin{defin} \label{d:repr}  \cite{Me-FRepres03,GM-hns06}
	Let $X$ be
	an $S$-space.
	\ben
	\item
	A \textit{Banach representation}\index[t]{representation of actions on Banach spaces} of \((S,X)\) on a Banach space \(V\) is a pair \((h,\alpha)\), with
	$$h\colon  S \to \Theta(V), \ \ \a\colon  X \to V^*,$$
	where \(h\colon S\to\Theta(V)\) is a strongly continuous unital co-homomorphism and \(\alpha\colon X\to V^*\) is a bounded weak-star continuous \(S\)-map for the dual action
		$S \times V^* \to V^*, \ (s \varphi)(v):=\varphi(vs).$
		\begin{equation*}
		\xymatrix{ S \ar@<-2ex>[d]_{h} \times  X \ar@<2ex>[d]^{\a} \ar[r]  & X \ar[d]^{\a} \\
			\Theta^{op} \times V^* \ar[r]  &  V^* }
	\end{equation*}
	Replacing strong operator continuity of \(h\) by weak operator continuity gives a \textit{weakly continuous Banach representation}.
	In either case the representation is \textit{proper} if \(\alpha\) is a topological embedding.
	Note that when
	\(X\) is compact, the boundedness of a weak-star continuous map \(\alpha\colon X\to V^*\) is automatic.

	\item If in (1) $S:=G$ is a group then,
	necessarily, $h(G)$ is a subgroup of $\Is(V)$.

	\item
	If $\K$ is a subclass of the class of Banach spaces, say
	that a dynamical system $(S,X)$ is
	$\K$-representable (weakly $\K$-representable) if there exists a strongly (respectively, weakly) continuous
	proper representation of $(S,X)$ on a Banach space $V \in \K$.
	\item
	A dynamical system $(S,X)$ is said to be (weakly)  \emph{$\K$-approximable}
	if $(S,X)$ can be embedded in a product of (respectively, weakly) $\K$-representable $S$-spaces.
	\item
	For a topological group $G$ the $\K$-\emph{representability} will mean that there exists
	an embedding (equivalently, a co-embedding) of $G$ into the
	group $\Is(V)$ where $V \in \K$ and $\Is(V)$ is endowed with the strong operator topology. %
		\item
	Definition of representability becomes especially simple for cascades.
	Let $(\Z, X)$ be an invertible
	cascade induced by a selfhomeomorphism $\sigma \colon X \to X$. Then
	$(\Z, X)$ is representable on $V$ if and only if
	there exist: a linear isometric
	operator $T \in \Is(V)$ and a topological embedding $\a \colon X
	\hookrightarrow B_{V^*}$ into the weak-star compact unit ball $B_{V^*}$ such
	that $\a(\sigma x)= T \a(x)$ for every $x \in X$. Here $T=h(1)$ for the corresponding representation.
	\een
\end{defin}

\begin{remark} \label{r:Tel} (Canonical Teleman representation)
	 a classical result of Teleman \cite{Te}
	(see also the survey of Pestov \cite{Pe-where99} for a detailed discussion) asserts
	that every (Hausdorff) topological group can be embedded into $\Is(V)$ for some Banach space $V$ (namely, one can take $V:=\RUC(G)$).
	Furthermore, every compact jointly continuous \(G\)-system
	$X$ has a proper representation on $V:=C(X)$, where one can identify $x\in X$
	with the point mass $\delta_x$ viewed as an element of the dual space $C(X)^*$.
	However, the Banach spaces $\RUC(G), C(X)$ very rarely are in a nice class.
\end{remark}

\sk
\begin{remark} \label{r:Eb-RN}
	We consider in particular the following classes of Banach spaces: Hilbert, Reflexive, Asplund, and Rosenthal spaces.
	A reflexively (Asplund) representable
	compact dynamical system is a dynamical version of
	the purely topological notion of an \emph{Eberlein} (respectively,
	a \emph{Radon-Nikodym}) compactum, in the sense of Amir and
	Lindenstrauss (respectively, in the sense of Namioka). Notation of such $S$-systems simply will be: Eberlein and (RN). Sometimes we say reflexively representable or Asplund representable, respectively.
\end{remark}

\begin{defin} \label{d:DSclasses}
	We say that an $S$-space $X$ is
	\emph{Weakly Radon-Nikod\'ym} (WRN) when it is Rosenthal representable.
\end{defin}

\begin{remark} \label{r-automat}
A weakly continuous co-homomorphism $h\colon S\to\Theta(V)$
is strongly continuous in each of the following cases.
(a) $S$ is a semitopological group and $V$ is reflexive.
(b) $S$ is a locally compact Hausdorff topological group.
(c) $S$ is a topological group metrizable by a complete metric.
The same holds for homomorphisms.
For (a) see \cite[Theorem 2.8]{Me-OperTop01} and, for topological groups,
Corollary~\ref{c:w=s}.
	For the last two assertions see
	\cite{BJM}.
\end{remark}

\begin{lem} \label{l:repr}
Every Banach representation \((h,\alpha)\) of an \(S\)-space \(X\) on a Banach space \(V\) induces the topological \(S\)-compactification
\[
\alpha\colon X\longrightarrow Y:=\overline{\alpha(X)}^{\,w^*}\subset V^*.
\]

\end{lem}
\begin{proof}
	Choose \(r>0\) such that \(\alpha(X)\subset rB_{V^*}\). This ball is weak-star compact, and by Lemma \(\ref{l:opp}\) and rescaling, the dual action on it is jointly continuous. The equivariance of \(\alpha\) makes \(Y\) invariant, and \(\alpha(X)\) is dense in \(Y\).
\end{proof}

The following definition is well known (under different names and
sometimes replacing ``right" by ``left") for topological group
actions \cite{Vr-Embed77,Vr-loccom78} and for semigroups \cite{IM, BJM,
	Ru, BH96}.

\begin{defin} \label{d:ruc}
	Let $\pi\colon S\times X \to X$ be a given action. A bounded function
	$f \in C(X)$ is said to be {\it right uniformly continuous}\index[t]{right uniformly continuous} (other names: \textit{$\pi$-uniform}\index[t]{$\pi$-uniform} or, $G$-uniform)
	if the orbit map ${\tilde f}\colon S \to C(X)$ is continuous. Or,
	equivalently, for every $s_0 \in S$ and $\varepsilon
	>0$ there exists a neighborhood $U$ of $s_0$
	such that $|f(sx)-f(s_0x)| < \varepsilon$ for every $(s,x) \in U
	\times X$.
\end{defin}

For every $S$-space $X$ denote by $\textrm{RUC}_S(X)$, or, by
$\textrm{RUC}(X)$\index[s]{RUC}
 (where $S$ is understood) the set of all
functions on $X$ that are right uniformly continuous.
Another common name used
in some publications (as well as here) is \textit{$\pi$-uniform} function and the notation $C_{\pi}(X)$.

\begin{exer} \label{exer:Prop-pi-unif}
Let $X$ be an $S$-space. Show that
\ben
\item $\RUC_S(X)$ is a closed unital $S$-invariant subalgebra of $C(X)$.
\item If $f\in\RUC_S(X)$ and $r>0$, then $h(x):=\min\{|f(x)|,r\}$ defines a function in $\RUC_S(X)$.
\een
\end{exer}

\begin{lem} \label{f-c=r}
	Let $X$ be compact and $\pi \colon S \times X \to X$ be an action with
	continuous translations. TFAE:
	\ben
	\item
	$\pi \colon S \times X \to X$ is continuous;
	\item
	$C(X)=\RUC_S(X)$;
	\item
	$C(X) \times S \to C(X), (f,s) \mapsto fs$ is continuous. \een
\end{lem}
\begin{proof}
(1) $\Rightarrow$ (2). Fix $f\in C(X)$, $s_0\in S$ and $\eps>0$.
By joint continuity the open set $\{(s,x):|f(sx)-f(s_0x)|<\eps\}$
contains $\{s_0\}\times X$. By compactness it contains $U\times X$
for some $U\in N_{s_0}(S)$.

(2) $\Rightarrow$ (1). If $(s_i,x_i)\to(s,x)$, then for each $f\in C(X)$
\[
 |f(s_ix_i)-f(sx)|\leq\|fs_i-fs\|_\infty+|f(sx_i)-f(sx)|\longrightarrow 0.
\]
Indeed, $f$ is RUC and the $s$-translation is continuous. Thus $s_ix_i\to sx$,
since $C(X)$ determines the topology of the compact Hausdorff space $X$.

	Finally, (2) implies (3) by the estimate
	$\|fs-f_0s_0\|\leq\|f-f_0\|+\|f_0s-f_0s_0\|$.
	Conversely, fixing $f$ in (3) gives (2).

\end{proof}

If $X=S$ with the left regular action of $S$ on itself by left
translations, then we simply write $\textrm{RUC}(S)$. If $S=G$ is
a topological group, then $\textrm{RUC}(G)$ is the set of all
bounded right uniformly continuous functions on $G$.

\begin{defin} \label{d:wruc}
If the orbit map $\tilde f\colon S\to C(X)$ is weakly continuous, we call $f$
{\it weakly right uniformly continuous} (see \cite{BJM}). These functions form
a norm-closed linear subspace $\mathrm{WRUC}(X)$ of $C(X)$.

The universal separately continuous \(S\)-compactification of \(X\) is the Gelfand compactification associated with \(\mathrm{RMC}(X)\), the algebra of functions coming from separately continuous compact \(S\)-systems.
In general \(\mathrm{WRUC}(X)\subseteq\mathrm{RMC}(X)\), and strict inclusion is possible. Equality holds when $S$ is a $k$-space (Lemma~\ref{l:classes}(4)).
\end{defin}

\begin{thm} \label{t:C=R}
	A continuous action $S \times X \to X$ is Banach representable if and only if the $S$-space $X$ is $S$-compactifiable.
\end{thm}
\begin{proof}
A proper Banach representation gives a proper \(S\)-compactification by Lemma \ref{l:repr}. Conversely, let \(i \colon X\hookrightarrow K\) be a proper \(S\)-compactification. On \(V=C(K)\) put \(h(s)F=F\circ\breve s\) and \(\alpha(x)=\delta_{i(x)}\). Lemma \ref{f-c=r} gives strong continuity of \(h\), and \(\alpha\) is a topological embedding.
\end{proof}

Representability of a compact $G$-space $K$ on $V$ from a concrete class of Banach spaces is a much more complex and interesting problem. This involves important dynamical properties.

Let $\Acal$ be a Banach unital subalgebra of $C(X)$
and $\a_{\Acal}\colon X \to X^{\Acal}$ be the associated
$\Acal$-compactification of $X$. If $\Acal$  is {\it $S$-invariant} (that is, the function
$(fs)(x):=f(sx)$ lies in $\Acal$ for every $s \in S$)
then the spectrum $X^{\Acal} \subset \Acal^*$ admits the natural adjoint action
$S \times X^{\Acal} \to X^{\Acal}$ such that all translations
$\breve{s}\colon X^{\Acal} \to X^{\Acal}$ are continuous and
$\a_{\Acal}\colon X \to X^{\Acal}$ is $S$-equivariant. This gives the pair
$$(h,\a_{\Acal})\colon (S,X) \rightrightarrows (\Theta(\Acal)^{op}, B_{\Acal^*})$$
on the Banach space $\Acal$, where $h(s)(f):=fs$ and
$\a_{\Acal}(x)(f):=f(x)$. We call this pair the {\it canonical
$\Acal$-representation}. In general $h$ is an algebraic co-homomorphism.
It is strongly continuous iff $\Acal\subseteq\RUC_S(X)$ and weakly continuous
iff $\Acal\subseteq\mathrm{WRUC}(X)$, since $h(s)f=fs$ and the weak topology
of $\Acal$ is the one induced by $C(X)$.

\begin{thm} \label{p:RUC-comp}
	Let $X$ be an $S$-space. Assume that $\Acal$ is an $S$-invariant
	unital Banach subalgebra of $C(X)$.
	Then
	$\a_{\Acal}\colon X \to X^{\Acal}$ is a topological (i.e. jointly
	continuous) compactification of the $S$-space $X$ if and only if
	$\Acal \subset \RUC_S(X)$.

\end{thm}
\begin{proof}
	If $\Acal$ is a subalgebra of $\RUC_S(X)$ then by Definition
	\ref{d:ruc} the orbit map $\tilde{f}\colon S \to \Acal$ is norm
	continuous for every $f \in \Acal$. Therefore the canonical
	representation
	$$
	(h,\a_{\Acal})\colon (S,X) \rightrightarrows (\Theta(\Acal)^{op}, B_{\Acal^*})
	$$
	is a Banach representation. By Lemma \ref{l:repr}
	we get that the induced compactification $\a_{\Acal}\colon X \to
	X^{\Acal}$ is a topological compactification of the $S$-space $X$.

	Conversely, if $\a_{\Acal}\colon X \to Y:=X^{\Acal}$ is a topological
	compactification then $C(Y)=\textrm{RUC}_S(Y)$. This easily
	implies that $\Acal \subset \textrm{RUC}_S(X)$.
\end{proof}

\begin{cor} \label{Gelf} \
	\ben
	\item
	The closed unital $S$-invariant subalgebras of $\RUC_S(X)$ correspond bijectively
	to the equivalence classes of topological $S$-compactifications of $X$.

	\item
	The compactification $\beta_S\colon X \to X^{\RUC}$
	(for the algebra $\Acal:=\RUC_S(X)$) is the maximal
	topological compactification of the $S$-space $X$. \een
\end{cor}

\begin{cor} \label{Tel}  \
	\ben
	\item
	Every Hausdorff topological group is Banach representable.

	\item
	Every Hausdorff topological group embeds into the group $H(K)$ of
	homeomorphisms of some compact space $K$, endowed with the compact-open topology.
	\een
\end{cor}

The maximal jointly continuous compactification
$\beta_S\colon S \to S^{\textrm{RUC}}$ defined for the left regular action
$(S,S)$ is the semigroup version of the so-called ``greatest
ambit". Clearly, $S$ is compactifiable iff $\beta_S$ is
a proper compactification. Every Hausdorff topological group
$G:=S$ is compactifiable because the algebra $\textrm{RUC}(G)$
separates points and closed subsets.
It follows that the corresponding canonical Teleman representation (Remark \ref{r:Tel})
$$(h,\beta_S)\colon (G,G) \rightrightarrows (\Theta(V)^{op},
B_{V^*})$$ on $V:=\textrm{RUC}(G)$ is proper. Since $\beta_S(g)=g\beta_S(e)$,
the orbit map of $\beta_S(e)$ is a topological embedding. Thus the co-homomorphism
$h$ is a topological co-embedding, and $g\mapsto h(g^{-1})$ is a topological
group embedding of $G$ into $\Is(V)$ with the strong operator topology.
The corresponding proper compactification $\beta_S\colon G \hookrightarrow
G^{\textrm{RUC}}$ is the {\it greatest ambit of $G$} (see, for
example, \cite{Te, Br, Usp-comp,Pe-nbook,Vr-book75}). By Lemma~\ref{l:opp}
the dual action gives the topological group embedding
$G\hookrightarrow\Homeo(B_{V^*})$, $g\mapsto(\varphi\mapsto g\varphi)$,
where $B_{V^*}$ carries the weak-star topology and $\Homeo(B_{V^*})$ the compact-open topology.

Note that the maximal $S$-compactification $\beta_S\colon X
\to X^{\textrm{RUC}}$ may not be an embedding even for Polish
topological group $S:=G$ and a Polish phase space $X$ (see
Theorem \ref{t:notGTych} below); hence $X$ is not $G$-compactifiable. If $S$ is
discrete then $\beta_S X=X^{\textrm{RUC}}$ coincides with the
usual maximal compactification $\beta X=X^{C(X)}$.

\begin{remark}\label{rf:MaxScomp}
	Compactification $\beta_S$ is an $S$-space analogue of the standard maximal (Stone-\^{C}ech)
	compactification. Clearly, $X$ is $S$-Tychonoff iff the maximal
	$S$-compactification $\beta_S$ is proper iff $\RUC_S(X)$ separates distinct points
	and separates each point from every closed subset missing it.
\end{remark}

\begin{exer} \label{r:trivial-cases}  \
	Let $Z:=X \sqcup Y$ be a disjoint sum of $S$-spaces. Then $f \in
	\RUC(Z)$ iff $f|_X \in \RUC(X)$ and $f|_Y \in \RUC(Y)$. It
	follows that $Z$ is $S$-compactifiable iff $X$ and $Y$ are
	$S$-compactifiable.
\end{exer}

\begin{cor} \label{c:representability} For every $S$-space $X$
	TFAE:
	\begin{enumerate}
		\item The $S$-space $X$ is Banach representable.
		\item $X$ is $S$-Tychonoff.
		\item $X$ admits an equivariant topological embedding into a compact $S$-space with jointly continuous action.
		\item $\beta_S\colon X\to\beta_S X$ is a proper compactification.
		\item $\RUC_S(X)$ separates distinct points and separates each point from every closed subset missing it.

	\end{enumerate}
\end{cor}

\sk
\subsection{Cyclic $G$-compactifications}

\label{s:cyclic}

A function $f\colon X\to\R$ on a $G$-space $X$ lies in $\RUC(X)$ iff
it comes from a $G$-flow. By Corollary~\ref{Gelf} the largest
$G$-compactification from which $f\in\RUC(X)$ comes is
$i_\beta\colon X\to\beta_G X$. The smallest is
$\pi_f\colon X\to |\Acal_f|=X^{\Acal_f}$, where $\Acal_f:=\lan fG\ran$
is the closed unital algebra generated by the translates of $f$.
Following \cite{GM-hns06} we call it the \emph{cyclic $G$-compactification}\index[t]{cyclic compactification}
of $f$ and $\Acal_f$ the \emph{cyclic $G$-algebra} of $f$.

Here is a concrete realization of the \emph{cyclic $G$-system} $X_f$.
Let $I=[-\|f\|,\|f\|]\subset\R$ and $\Om=I^G$, the
product space equipped with the compact product topology. We let
$G$ act on $\Om$ by $g\om(h)=\om(hg),\ g,h\in G$.
Define the continuous map
$$
f_{\sharp}\colon X \to \Om, \hskip 0.3cm f_{\sharp}(x)(g)=f(gx)
$$
and the closure $X_f:= {\cls} (f_{\sharp}(X))$ in $\Om$. Note that
$X_f = f_{\sharp}(X)$ whenever $X$ is compact.

Denoting the unique continuous extension of $f$ to $\beta_G X$ by
$\tilde f$ (it exists because $f \in \RUC(X)$) we now define a map
$$
\psi\colon \beta_G X \to X_f \quad \text{by} \quad \psi(y)(g)= \tilde
f(gy), \qquad y\in \beta_G X, \ g\in G.
$$
Let $pr_e\colon \Om \to \R$ denote the  projection of $\Om=I^G$ onto
the $e$-coordinate and let $F_e:=pr_e \rest_{X_f}\colon X_f \to \R$ be
its restriction to $X_f$. Thus, $F_e(\om):=\om(e)$ for every $\om
\in X_f$.

Let $\pi\colon\beta_G X\to|\Acal_f|$ be the factor map induced by
$\Acal_f\subseteq\RUC(X)$. The action on $\Om$ need not be jointly
continuous, but its restriction to $X_f$ is jointly continuous.

\begin{prop} \label{f:X_f}   \cite{GM-hns06} Let $X$ be a $G$-space and  $f \in \RUC(X)$.
	\begin{enumerate}
		\item
		Each $\om \in X_f$ is an element of $\RUC(G)$. That is, $X_f
		\subset \RUC(G)$.
		\item
		The map $\psi\colon \beta_G X \to X_f$ is a continuous homomorphism of
		$G$-systems. The dynamical system $(G,|\Acal_f|)$ is isomorphic to
		$(G,X_f)$ and the diagram
		\begin{equation*}
			\xymatrix@C=3.5em{ X \ar[d]_{\pi_f} \ar[r]^{i_{\beta}} \ar[dr]_(.24){f_{\sharp}} &
				\beta_G X \ar[dl]^(.24){\pi} \ar[d]^{\psi} \ar[dr]^{\tilde{f}} & \\
				|\Acal_f| \ar[r]  &  X_f \ar[l] \ar[r]^{F_e} & \R & }
		\end{equation*}
		commutes.
		\item $f=F_e \circ f_{\sharp}$.
		Thus $f$
		comes from the system $X_f$. Moreover, if $f$
		comes from a system $Y$ and a $G$-compactification $\nu\colon X \to Y$
		then there exists a homomorphism $\a\colon Y \to
		X_f$ such that $f_{\sharp}=\a \circ \nu$.
		In particular, $f \in \Acal_f \subset \Acal_{\nu}$.
	\end{enumerate}
\end{prop}

\begin{proof}
	(1) $f \in \RUC(X)$ implies that $f_{\sharp}(X)$ is a uniformly
	equicontinuous subset of $I^G$ (endowing $G$ with its right
	uniform structure). Thus, the pointwise closure ${\cls} (f_{\sharp}(X)) =
	X_f$ is also uniformly equicontinuous. In particular, for every
	$\omega \in X_f$ the function $\omega\colon G \to I$ is right uniformly
	continuous.

(2) Apply the construction in the proof of Fact~\ref{GRS} to $F=fG$.
The evaluation map is $f_\sharp$ (with repeated coordinates if some translates coincide)
and $\lan F\ran=\Acal_f$. Hence there is a homeomorphism
$j\colon|\Acal_f|\to X_f$ with $j\circ\pi_f=f_\sharp$.
It is equivariant since this holds on $\pi_f(X)$ and each fixed translation
is continuous on both spaces. Theorem~\ref{p:RUC-comp} gives joint continuity on $X_f$.
The maps $\psi$ and $j\circ\pi$ into $\Om$ are continuous and agree on
$i_\beta(X)$, hence coincide. Similarly $F_e\circ\psi=\tilde f$.

	(3) Clearly, $F_e ( f_{\sharp}(x))=f_{\sharp}(x)(e)=f(ex)=f(x)$
	for every $x\in X$. If $f=F\circ\nu$ for $F\in C(Y)$, define
	$\a(y)(g)=F(gy)$. This gives a continuous $G$-map into $\Om$ with
	$\a\circ\nu=f_{\sharp}$. Since $\nu(X)$ is dense in $Y$ and $Y$ is compact,
	$\a(Y)=X_f$. Moreover, $\Acal_{\nu}$ is a closed unital $G$-invariant
	subalgebra containing $f$, so $\Acal_f\subseteq\Acal_{\nu}$.
\end{proof}

\begin{exer}\label{ex:cyclic-Hilbert-sphere}
Let $H$ be an infinite-dimensional real Hilbert space and let
$G=\Is(H)$ carry the strong operator topology. Fix $v\in\s_H$.
For $X=\s_H$ with the norm topology put $f(x)=\lan x,v\ran$.
Show that $f\in\RUC(X)$ and that the cyclic compactification
$f_\sharp\colon X\to X_f$ is equivalent to the inclusion
$\s_H\hookrightarrow (B_H,w)$.
Is the cyclic compactification still proper if we take
$X=B_H$ with the norm topology and the same function?
\end{exer}

\begin{remark} \label{r:X_f} \
	\ben
	\item
	For a compact
	$G$-space $X$ clearly $\beta_G X$ can be replaced by $X$.
	\item
	If $X:=G$ with the usual left action then $X_f$ is the pointwise
	closure of the $G$-orbit $Gf:=\{gf\}_{g \in G}$ of $f$ in
	$\RUC(G)$. Hence $(X_f,f)$ is a point-transitive pointed $G$-system.
	\item
	As expected by the construction the cyclic $G$-systems $X_f$
	provide ``building blocks" for compact $G$-spaces. That is, every
	compact $G$-space can be embedded into the $G$-product of
	$G$-spaces $X_f$.
	\item
	Proposition~\ref{f:X_f}  %
	actually says that the
	compactification $f_{\sharp} \colon X \to X_f$ is {\it minimal}
	(in fact, {\it the smallest}) among all the $G$-compactifications
	$\nu \colon X \to Y$ such that $f \in \RUC(X)$
	comes from $\nu$. The {\it maximal} compactification in the same
	setting is clearly $i_{\beta} \colon X \to \beta_G X$.
	\item When $G$ is uniformly Lindel\"{o}f (e.g.
	when $G$ is second countable) the compactum $X_f$ is metrizable.
	\een
\end{remark}

In Section \ref{s:cyclAff} we consider also  \textit{cyclic affine} $G$-compactifications.

\begin{exer} \label{l:LO-X_f}
	Let $G \times X \to X$ be a continuous action of a topological group $G$ on a topological space $X$ and let $\leq$ be a linear order on $X$ preserved by the translations. Assume that $f\colon X \to [a,b]$ is a RUC function which respects the order. Then the cyclic $G$-compactification $X_f$ admits a linear order $\leq_f$ whose interval topology is the topology of $X_f$.
	The translations preserve $\leq_f$, and
	the compactification map $f_{\sharp} \colon X \to X_f$ and the natural extension $F_e \colon X_f \to \R$ both respect the linear orders.
\end{exer}

\sk
\section{Actions and the completion of uniform spaces} \label{s:ActCompl}

Let $\pi\colon G\times X\to X$ be an action of a topological group on a metric space $(X,d)$. Consider the following three properties of $d$.

\begin{itemize}
	\item [(I)] $d(gx,gy)=d(x,y)$ for every $g\in G$ and $x,y\in X$.
	\item [(B)] $
	\forall \eps>0 \ \exists U \in N_e \  \  \quad \quad \quad d(ux,x) < \eps \ \ \ \ \forall x \in X \ \forall u \in U.
	$
	\item [(U)] For every $\eps>0$ there exist $U\in N_e$ and $\delta>0$ such that
	$d(ux,uy)<\eps$ whenever $d(x,y)<\delta$ and $u\in U$.
\end{itemize}

The metrics satisfying (I) are the $G$-invariant metrics. Those satisfying (B)
are called \emph{bounded} with respect to the action. Property (U) is a
prototype of what we call \emph{uniform actions}.

Clearly (I) implies (U). By the triangle inequality, (B) is equivalent to the following condition.

\begin{itemize}
	\item [(B')] For every $\eps>0$ there exist $U\in N_e$ and $\delta>0$ such that
	$d(u_1x,u_2y)<\eps$ whenever $d(x,y)<\delta$ and $u_1,u_2\in U$.
\end{itemize}
Indeed, apply (B) with $\eps/3$ and take $\delta=\eps/3$. Conversely, put $y=x$ and $u_2=e$. Taking $u_1=u_2$ in (B') gives (U).
Very basic examples show that these implications are not reversible.

\begin{exer} \label{exer:IBU}\label{ex:continuityACTION} \
	\begin{itemize}
		\item Consider the linear action of the circle group $G=\T$ on the plane $X=\R^2$.
		Then the Euclidean metric $d$ on $\R^2$ is in (I) (hence, in (U)) but not in (B).
		\item Consider the usual linear action of the group of all positive reals $\R_+$ on $\R$. Then the usual metric $d$ on $\R$ is in (U) but not in (I).
	\end{itemize}
\end{exer}

The invariant metrics (i.e., with property (I)) are perhaps very welcome but they consist very  restrictive class. The class (B) is not comparable with (I). All compact metric $G$-spaces are in (B). The class (U) is very large. It contains both (I) and (B) and many other interesting classes. For a warming up example:
any continuous linear action on a normed space leads to the class (U).
More generally, let $\pi\colon G\times X\to X$ be a jointly continuous action by automorphisms of a metrizable topological group $X$, and let $d$ generate its right uniformity. Then $d$ satisfies (U) by continuity at $(e_G,e_X)$ and the identity $u(xy^{-1})=(ux)(uy)^{-1}$.

The uniform generalizations of (I), (B) and (U) we give below in Definitions \ref{d:equic}, \ref{d:equiun}, \ref{d:qb},   respectively.

\sk
$\bullet$ \textbf{(Uniformly) equicontinuous actions}\index[t]{(uniformly) equicontinuous action}
\sk

\begin{defin} \label{d:equic}
 Let $\pi\colon S \times X \to X$ be a semigroup action.
	A uniformity $\U$ on $X$ is:
	\begin{enumerate}

		\item \emph{equicontinuous} if (the set of all translations is equicontinuous)
		$$
		\forall x_0 \in X \ \forall \eps \in \U \ \exists O \in N_{x_0} \    \ \ (sx_0,sx  ) \in \eps \ \ \ \ \forall x \in O \ \forall s \in S.
		$$
		\item \emph{uniformly equicontinuous} if (the set of all translations is uniformly equicontinuous)
		$$
		\forall \eps \in \U \ \exists \delta \in \U \    \ \ (sx,sy  ) \in \eps \ \ \ \ \forall (x,y) \in \delta \ \forall s \in S.
		$$
		\item If the conditions (1) or (2) are true for a subset $P \subseteq S$ then we say that $P$ acts equicontinuously or uniformly equicontinuously, respectively.
	\end{enumerate}
\end{defin}

	Let $d\leq r<\infty$ be a (pseudo)metric on an $S$-space $X$. Define
	$$d^*(x,y):=\sup_{s\in S^1}d(sx,sy).$$
	Then $d^*$ is a (pseudo)metric and $d\leq d^*\leq r$, since the identity belongs to $S^1$.
	Hence $\tau_d\subseteq\tau_{d^*}$ and $\U_d\subseteq\U_{d^*}$.

	\begin{exer} \
		\begin{enumerate}
			\item $\U_{d^*}=\U_d$ if and only if the translations are uniformly equicontinuous on $(X,d)$.
			\item $\tau_{d^*}=\tau_d$ if and only if the translations are equicontinuous on $(X,d)$, with neighborhoods taken in $\tau_d$.
		\end{enumerate}
	\end{exer}

	\begin{lem} \label{l:UnifEquicUse}
		Let $\pi\colon G\times X\to X$ be a group action on a uniform space $(X,\U)$. TFAE:
		\begin{enumerate}
			\item This action is $\U$-uniformly equicontinuous.
			\item There exists a (bounded) family of pseudometrics $\{p_i\}$ on $X$ which generates $\U$ and each $p_i$ is $G$-invariant.
		\end{enumerate}
	\end{lem}
	\begin{proof} (2) implies (1) by invariance of the generating pseudometrics.
		For (1) $\Rightarrow$ (2), choose pseudometrics $q_i\leq 1$ generating $\U$ and put $p_i(x,y)=\sup_{g\in G}q_i(gx,gy)$.
		Each $p_i$ is $G$-invariant. Uniform equicontinuity gives, for each $\eps>0$, an entourage on which $p_i\leq\eps/2$.
		Since $q_i\leq p_i$, the $p_i$ generate $\U$.
	\end{proof}

\begin{defin} \label{d:contr-ps} \
\begin{enumerate}
	\item A pseudometric $d$
	on a semigroup $S$ is {\it right contractive} if $d(xs,ys) \leq
	d(x,y)$ for every $x,y,s \in S$.
	\item
	A uniform structure $\U$ on a semigroup $S$ is \emph{right
		invariant} (see also \cite[p. 98]{FS} and Lemma \ref{l:rightinv})
	if for every $\eps \in \U$ there exists $\delta \in \U$ such
	that $\delta \subset \eps$ and $(sx,tx) \in \delta$ for every
	$(s,t) \in \delta$, $x \in S$.

\end{enumerate}
\end{defin}

\begin{lem} \label{l:rightinv} Let $\U$ be a compatible uniform structure
	on a topological semigroup $S$. The following conditions are
	equivalent: \ben
	\item
	$\U$ can be generated by a
	family of right contractive pseudometrics.
	\item
	$\U$ is right invariant on $S$.
	\item
	The right action of $S$ on itself is $\U$-uniformly
	equicontinuous (that is, for every $\varepsilon \in \U$ there
	exists $\delta \in \U$ such that $(sx,tx) \in \varepsilon$ for
	every $(s,t) \in \delta$, $x \in S$). \een
\end{lem}
\begin{proof}
	The implications (1) $\Rightarrow$ (2) and (2) $\Rightarrow$ (3)
	are trivial.

	For (3) $\Rightarrow$ (1), choose pseudometrics $d_i\leq 1$ generating $\U$ and put
	$d_i^*(x,y)=\sup_{s\in S^1}d_i(xs,ys)$. Since $tS^1\subseteq S^1$ for $t\in S$, the $d_i^*$ are right contractive.
	Uniform equicontinuity of the right translations, together with $d_i\leq d_i^*$, shows that they generate $\U$.
\end{proof}

\begin{exer} \label{e:unif-eq} \
	\ben
	\item For every topological group $G$ the
	right uniformity $\mathcal{R}(G)$ of $G$ is the \emph{unique} right
	invariant compatible uniformity on $G$, \cite[Lemma 2.2.1]{RD}.
	\item
	Let $(X,\U)$ be a uniform space and $\U_{\sup}$ be the
	corresponding uniformity on $\textrm{Unif}(X,X)$. Assume
	that $S$ is a subsemigroup of $\textrm{Unif}(X,X)$. Then the
	subspace uniformity $\U_{\sup}|_S$ on $S$ is right invariant.
	\een
\end{exer}

The following proposition is an equivariant version of the well
known Arens--Eells embedding construction \cite{AE}.

\begin{prop} \label{l:AE}
	Let $S \times X \to X$ be a continuous contractive action of a
	semigroup $S$ on a
	bounded metric space $(X,d)$.
	Then there exists a normed (equivalently: {\it Banach}) space $E$
	and an equivariant pair
	$$
	(h,\a)\colon (S,X) \rightrightarrows (\Theta(E),E)
	$$
	such that $h\colon S \to \Theta(E)$ is a strongly continuous
	homomorphism and $\a\colon X \to E$ is an isometric embedding.
\end{prop}
\begin{proof}
	It suffices to construct a normed space $E$. Each contraction extends uniquely to its Banach completion, and approximation by vectors of $E$ gives continuity of every orbit map there, since the operators have norm at most one.
	Since the metric is bounded we can suppose that $X$ contains a
	fixed point $z$ (adjoining if necessary a fixed point $z$ and
	defining $d(x,z)=diam (X,d) <\infty$ for every $x \in X$). We can
	use the {\it Arens-Eells isometric embedding}
	$$i\colon X \to A(X), \ x \mapsto x-z$$
	(see \cite{AE}) of a pointed metric space $(X,z,d)$ into a normed
	space $(A(X), ||\cdot ||)$.
	The elements of $A(X)$ are the formal sums of the form
	$\sum_{i=1}^n c_i(x_i-y_i)$, where $x_i, y_i \in X$ and $c_i \in
	\R$. Define the natural left action
	$$S \times A(X) \to A(X), \ \
	\ s\sum_{i=1}^n c_i(x_i-y_i):=\sum_{i=1}^n
	c_i(sx_i-sy_i).$$ The desired norm on $A(X)$ is defined by setting
	\begin{equation} \label{eq:ArensEells}
	||u||:=\inf \sum_{i=1}^n |c_i|d(x_i,y_i)
	\end{equation}

	where we compute the infimum with respect to the all presentations
	of $u \in A(X)$ as the sums $u=\sum_{i=1}^n c_i(x_i-y_i)$ with
	$x_i, y_i \in X$. This explicit description shows that $||su||
	\leq ||u||$ for every $s \in S$ because $d(sx_i,sy_i) \leq
	d(x_i,y_i)$. Therefore the action $S \times X \to X$ can be
	extended to the canonically defined action $S \times A(X) \to
	A(X)$ by contractive linear operators. For each molecule $u$, the formula for $su$ expresses its orbit map as a finite linear combination of continuous maps $s\mapsto i(sx_i)$ and $s\mapsto i(sy_i)$.
	Thus $h\colon S\to\Theta(A(X))$ is strongly continuous, and $i$ is an equivariant isometric embedding. In particular, separate continuity of the original action suffices (Exercise~\ref{r:simple}).
\end{proof}

	For an action with a fixed base point, Pestov's pointed free Banach space construction \cite{Pe-free} applies to arbitrary metric spaces.
	Schr\"oder \cite{Sc} proved that a continuous contractive (\emph{nonexpansive}) semigroup action on $(X,d)$ admits an equivariant isometric embedding into a Banach space with a linear contractive action if and only if every orbit $Sx$ is bounded.

\sk

$\bullet$ \textbf{Bounded and equiuniform actions}
\sk

\begin{defin} \label{d:equiun}
	Let
	$\pi\colon S\times X\to X$ be an action and $\U$ a uniformity on $X$, compatible with the given topology unless otherwise indicated. Conditions (1)--(3) also apply to a continuous uniformity by considering the action on $(X,\U)$. We call the action
	\ben
	\item
	{\it $\U$-saturated} if every $s$-translation ${\tilde s}\colon X \to X$
	is $\U$-uniform.
	Equivalently, $s^{-1}\eps\in\U$ for every $(s,\eps)\in S\times\U$, where $s^{-1}\eps:=\{(x,y)\in X\times X:(sx,sy)\in\eps\}$. Thus
	$$
	\forall \eps \in \U \ \  \forall s \in S \ \ \exists \delta \in \U \ \ \ \ (sx,sy) \in \eps  \ \ \forall (x,y) \in \delta.
	$$
	If $\U$ is saturated then the corresponding homomorphism
	$$h_{\pi}\colon S \to \textrm{Unif}(X,X), \ s \mapsto \breve{s}$$ is well defined.
	\item
	{\it $\U$-bounded at $s_0$} if for every $\varepsilon \in \U$
	there exists a neighborhood $U\in N_{s_0}$ such that $(s_0x,sx) \in
	\varepsilon$ for each $x\in X$ and $s\in U$. If this condition holds
	for every $s_0 \in S$ then we simply say \emph{$\U$-bounded}\index[t]{$\U$-bounded} or
	$\U$ is a \emph{bounded} uniformity;

	\item  \emph{$\U$-equiuniform}\index[t]{equiuniform}
	if it is $\U$-saturated and $\U$-bounded.
	Sometimes we say also that $\U$ is an {\it equiuniformity}.
	It is equivalent to say that the corresponding homomorphism
	$h_{\pi}\colon S \to \textrm{Unif}(X,X)$ is continuous.
		\item \emph{$(\xi,\U)$-equiuniform} if
	$\xi$ and $\U$  are compatible uniformities on $S$ and $X$ respectively
	such that the left actions $\nu\colon S \times S \to S$ and $\pi\colon S\times X \to X$ are saturated
	and the associated homomorphisms $h_{\pi}\colon S \to \textrm{Unif}(X,X)$, \ $h_{\nu}\colon S
	\to \textrm{Unif}(S,S)$ are uniform maps.
	\een
\end{defin}

For group actions, $\pi\colon G\times X\to X$ is $\U$-bounded iff the family
of orbit maps $\{\tilde{x}\colon G\to X:x\in X\}$ is equicontinuous.

	For a given $S$, denote by $\rm{EUnif}^S$\index[s]{$\rm{EUnif}^S$ Equiuniform} the class of triples $(X,\U,\pi)$ where $(X,\U)$ is a $T_2$-uniform space and $\pi\colon S\times X\to X$ is an equiuniform action.
	This class is closed under products and $S$-invariant subspaces.

\begin{exer} \label{exer:bound-e}
Let $S$ be a monoid whose right translations $\rho_s\colon S\to S$ are open maps (e.g., a topological group). Then $\pi\colon S\times X\to X$ is $\U$-bounded at $e$ iff it is $\U$-bounded at every $s_0\in S$.
\end{exer}

\begin{exer} \label{e:easy} \
	\ben
	\item
	Every $\U$-equiuniform action is jointly continuous for the topology $top(\U)$ on $X$.
	\item The coset $G$-space $G/H$ (Example \ref{e:gr-unif}) is $\U_R$-equiuniform for every topological group $G$ and a subgroup $H$. If $H$ is closed in $G$ then $(G/H,\U_R) \in \rm{EUnif}^G$.
	\item Every compact $S$-space with a jointly continuous action is equiuniform for its unique compatible uniformity. Thus $\rm{Comp}^S\subseteq\rm{EUnif}^S$ for the class $\rm{Comp}^S$ of such actions.
	\item Let $(X,\U)$ be a $T_2$-uniform space and $S$ a subsemigroup of $\rm{Unif}(X,X)$. If $S$ has an identity, assume it is $\mathrm{id}_X$.
	Then the evaluation action $S\times X\to X$ is $(\xi,\U)$-equiuniform for the uniformity $\xi$ inherited by $S$ from $\rm{Unif}(X,X)$.

	\item Let $S$ be a semigroup with a right invariant uniformity $\xi$, endowed with $top(\xi)$. If all left translations are uniformly continuous, then the left action $S\times S\to S$ is $(\xi,\xi)$-equiuniform.
	\item In terms of the covering uniformity $\cU$, the action is $\cU$-equiuniform iff for every $s_0\in S$ and every $P\in\cU$ there exist $V\in N_{s_0}$ and $Q\in\cU$ such that each $A\in Q$ satisfies $VA\subseteq B$ for some $B\in P$.

	\een
\end{exer}

\begin{exer} \label{exer:Gbound}
	Let $\U$ be a saturated uniformity on a $G$-space $X$, where $G$ is a topological group. Then the following conditions are equivalent:
	\begin{itemize}
		\item for every $\varepsilon \in \U$
		there exists a neighborhood $U \in N_{e}$ such that $(x,ux) \in
		\varepsilon$ for each $x\in X$ and $u\in U$.
		\item  the action of $G$ on $(X,\U)$ is equiuniform;
		\item the homomorphism
		$h\colon (G,\mathcal{U}_R)\to\Aut(X,\U)$ is uniformly continuous for the uniformity of uniform convergence on $\Aut(X,\U)$;
		\item the family of all orbit maps $\{\pi_x\colon (G,\mathcal{U}_R) \to (X,\U): x \in X\}$ is uniformly equicontinuous.
	\end{itemize}

\end{exer}

\begin{prop} \label{p:assoc}
	Let $S$ act equiuniformly on $(X,\U)$, and let $q\colon X\to X^*$ be the associated Hausdorff uniform quotient. Then the induced action $s\cdot q(x)=q(sx)$ is $\U^*$-equiuniform. In particular, $(X^*,\U^*)\in\rm{EUnif}^S$.
\end{prop}
 \begin{proof} Saturation implies that each translation preserves the equivalence relation $\bigcap\U$ and induces a uniform map on $X^*$ by Remark~\ref{l:KulpaAssUnif}. Boundedness passes to the quotient since the entourages $(q\times q)(\eps)$, $\eps\in\U$, form a base of $\U^*$.
\end{proof}

\begin{lem} \label{l:noteasy}
	Let $S$ be a semitopological semigroup acting on $(X,\U)$, and assume that each $s$-translation is continuous for $top(\U)$.
	\ben
	\item
	The family $\{s^{-1}\eps:s\in S^1,\ \eps\in\U\}$ is a subbase of a saturated uniformity $\U^S\supseteq\U$ with $top(\U^S)=top(\U)$.
	\item
	If the action is $\U$-bounded
	then it is also $\U^S$-bounded (hence, $\U^S$-equiuniform).
	\item
	If the action is $\U$-bounded ($\U$-saturated,
	$\U$-equiuniform, or $(\xi,\U)$-equiuniform)
	then the same action is also $\U_{fin}$-bounded
	($\U_{fin}$-saturated, $\U_{fin}$-equiuniform, or
	$(\xi,\U_{fin})$-equiuniform respectively).
	\een
\end{lem}
\begin{proof}
	(1) Since $e^{-1}\eps=\eps$, the initial uniformity for the translations by $S^1$ contains $\U$. Each translation is continuous for $top(\U)$, so the two uniformities induce the same topology. Saturation follows from $t^{-1}(s^{-1}\eps)=(st)^{-1}\eps$.

	(2) Fix $s\in S^1$, $\eps\in\U$ and $t_0\in S$. By $\U$-boundedness choose $W\in N_{st_0}(S)$ such that $(st_0x,wx)\in\eps$ for all $w\in W$ and $x\in X$. Since $t\mapsto st$ is continuous, there is $V\in N_{t_0}(S)$ with $sV\subseteq W$. Then $(t_0x,tx)\in s^{-1}\eps$ for all $t\in V$ and $x\in X$. This gives boundedness on the subbase and hence on $\U^S$.

	(3) Boundedness passes to $\U_{fin}$ since $\U_{fin}\subseteq\U$. By Lemma~\ref{l:TotBound}(c), $\U_{fin}$ is generated by the bounded $\U$-uniform real functions on $X$. If $\tilde{s}$ is $\U$-uniform, each such $f$ gives another such function $f\circ\tilde{s}$. Hence $\tilde{s}$ is $\U_{fin}$-uniform.
	Finally, the map $\textrm{Unif}(X,X)\to\textrm{Unif}(X_{fin},X_{fin})$, $f\mapsto f$, is uniform for the uniformities of uniform convergence, again because $\U_{fin}\subseteq\U$. Composing with $h_\pi$ proves the last assertion.
\end{proof}

\begin{lem} \label{l:completion1}\label{p:completion2gen} \
	\ben
	\item Let $\U$ be a saturated uniformity on $X$
	with respect to the action $\pi \colon S \times X \to X$. Let $Y$ be an
	$S$-invariant dense subset of $X$
	such that the induced action $\pi_Y \colon S \times Y \to Y$ is
	$\U|_Y$-bounded.
	Then the given action $S \times X \to X$ is $\U$-equiuniform and
	continuous.
	\item
	Let $\pi\colon S\times X \to X$ be a continuous $\U$-equiuniform
	action, where $\U$ is Hausdorff.
	Then the induced action on the completion ${\widehat \pi}\colon S\times
	\widehat X \to {\widehat X}$ is ${\widehat{\U}}$-equiuniform and continuous.
	In other terms: $(X,\U) \in \rm{EUnif}^S$ implies that $(\hat{X},\hat{\U}) \in \rm{EUnif}^S$.
	\een
\end{lem}
\begin{proof}
	(1) We show that the action $\pi \colon S \times X \to X$
	is $\U$-bounded.

	 Let $s_0 \in S$ and $\eps \in {\U}$. There exists
	an element $\eps_1 \in {\U}$ such that $\eps_1 \subset \eps$ and $\eps_1$ is a \textit{closed} subset of ${X} \times {X}$.
	Since $\pi_Y \colon S \times Y \to Y$ is $\U|_Y$-bounded
	one may choose a neighborhood
	$U(s_0)$ such that $(s_0y,sy) \in \eps_1$ for every $s \in U$ and
	$y \in Y$. For a given $x \in X$
	choose any net $(y_i)$ in $Y$ which tends to $x$. Then for any given pair $(s_0, s)$ we have $\lim_i s_0y_i=s_0x$ and $\lim_i sy_i=sx$. Since $\eps_1$ is closed, we obtain that $(s_0x,sx) \in \eps$ for every $s \in U$ and $x
	\in {X}$. Thus the (saturated) action is ${\U}$-bounded. The
	action is continuous by Exercise \ref{e:easy}.1.

	(2)
	Since every $s$-translation $X \to X$ is $\U$-uniform it follows that
${\widehat \pi}\colon S\times \widehat X \to {\widehat X}$ is a well-defined action (which extends $\pi$) with ${\widehat{\U}}$-uniform $s$-translations ${\widehat X} \to {\widehat X}.$ Now, the rest follows from (1).

\end{proof}

For group actions and separated uniformities, see \cite{Br,Me-EqComp84}. For semigroup actions, the separated case is treated in \cite[Proposition~4.9 and Corollary~4.10]{Me-cs07}, and the general correspondence in \cite[Theorem~4.9]{GM-prox10}.

\begin{thm} \label{t:samuel} %
	Let $X$ be an $S$-space. \ben
	\item Let $\U$ be a continuous uniformity on $X$ for which the action is $\U$-equiuniform. Then the Samuel map $u\colon X\to u(X,\U)$ is an $S$-compactification. It is injective iff $\U$ is separated, and proper iff $\U$ is separated and compatible with the given topology of $X$.
	\item Up to equivalence, the $S$-compactifications of $X$ correspond bijectively to the continuous totally bounded equiuniformities on $X$.
	\een
\end{thm}
\begin{proof}
	(1) By Lemma~\ref{l:noteasy}(3), the action is $\U_{fin}$-equiuniform. Pass to the associated Hausdorff quotient by Proposition~\ref{p:assoc}. Lemma~\ref{l:completion1}(2) gives a jointly continuous action on its completion, which is $u(X,\U)$ by Remark~\ref{r:Samuel}. Since $\U$ is continuous, the Samuel map is continuous for the given topology of $X$. The uniformity it induces is $\U_{fin}$, which has the same topology as $\U$ by Lemma~\ref{l:TotBound}. The assertions about injectivity and properness follow from Lemma~\ref{f:gal}.

	(2) Every $S$-compactification $\nu\colon X\to K$ induces the pullback of the compact uniformity of $K$. This uniformity is continuous and totally bounded. By Exercise~\ref{e:easy}(3) the action on $K$ is equiuniform, and the pullback is equiuniform by equivariance. Conversely, (1) gives the compactification associated to each continuous totally bounded equiuniformity. By Lemma~\ref{f:gal} the constructions are inverse up to equivalence, and density of $\nu(X)$ determines each extended translation.
\end{proof}

\sk
Now we give a compactifiability criterion for semigroup actions.

\begin{thm} \label{t:flows}
	For every Tychonoff $S$-space $X$ the following conditions are equivalent:
	\begin{enumerate}
		\item $X$ is $S$-compactifiable.
		\item
		$\RUC_S(X)$ separates points from closed subsets.
		\item There exists a Banach space $V$
		and a proper continuous representation
		$$
		(h,\a)\colon (S,X) \rightrightarrows (\Theta(V)^{op}, B_{V^*}).
		$$
		\item There exists a compact space $Y$ and a proper representation
		$$(h,\a)\colon (S,X) \rightrightarrows (C(Y,Y), Y).$$
		\item There exists a $T_2$-uniform space $(Y, \U)$ and a proper representation
		$$(h,\a)\colon (S,X) \rightrightarrows (\rm{Unif}(Y,Y), Y).$$

		\item The action is $\U$-bounded
		with respect to some compatible uniformity $\U$ on $X$.
		\item The action is $\U$-equiuniform  ($(X,\U) \in \rm{EUnif}^S$) with respect to a compatible uniformity $\U$.
	\end{enumerate}

If $S=G$ is a topological group, the ranges of the homomorphisms in (3)--(5) may be taken to be $\Is(V)^{op}$, $\Homeo(Y)$ and $\Aut(Y,\U)$, respectively. Equivalently, the homomorphism $g\mapsto h(g^{-1})$ takes values in $\Is(V)$ with ordinary composition, acting on $B_{V^*}$ by $T\cdot\varphi=\varphi\circ T^{-1}$.
\end{thm}
\begin{proof}
	(1)--(3) are equivalent by Corollary~\ref{c:representability}. Since $X$ is $T_1$, separation of points from closed sets includes separation of distinct points. For $V=\RUC_S(X)$ the canonical co-homomorphism is strongly continuous and, under (2), the evaluation map $x\mapsto\mathrm{ev}_x\in B_{V^*}$ is a weak-star topological embedding.

	(3) $\Rightarrow$ (4). For the representation $(h,\alpha)$ on $V$ in (3), put $Y=(B_{V^*},w^*)$ and compose $h$ with the adjoint embedding of Lemma~\ref{l:opp}.

	(4) $\Rightarrow$ (5). For compact $Y$ with its unique compatible uniformity, $C(Y,Y)=\textrm{Unif}(Y,Y)$ with the topology of uniform convergence.

	(5) $\Rightarrow$ (6). Pull back the uniformity of $Y$ along the embedding $\alpha$. The resulting uniformity on $X$ is compatible. Equivariance gives saturation, and continuity of $h$ for uniform convergence gives boundedness.

	(6) $\Rightarrow$ (7). By Lemma~\ref{l:noteasy}(1),(2), $\U^S$ is a compatible equiuniformity on $X$.

	(7) $\Rightarrow$ (1). Since $X$ is Hausdorff, its compatible equiuniformity is separated. Theorem~\ref{t:samuel}(1) gives a proper $S$-compactification.
\end{proof}

\sk
\nt\textbf{Simultaneous completions of $S$ and $X$}
\par\nopagebreak
Let $\pi\colon P \times X \to Z$ be a map. For $p_0
\in P$ and $x_0 \in X$ define \emph{left and right translations}
by
$$\lambda_{p_0}\colon X \to Z, \ \ x \mapsto \pi(p_0,x)$$ and
$$\rho_{x_0}\colon P \to Z, \ \ p \mapsto \pi(p,x_0)$$ respectively.
The map $\pi$ is \emph{left (right) continuous} if every left
(right) translation is continuous.

\begin{lem} \label{l:contpoints}
	Let $\pi\colon P \times X \to Z$ be a right continuous map, $P'$ and
	$X'$ be dense subsets of $P$ and $X$ respectively. Assume that the
	map $\lambda_{p'} \colon X \to Z$ is continuous for every $p' \in P'$
	and $Z$ is a regular space. Then if $P' \times X' \to Z$ is
	continuous at $(p',x')$ then $\pi\colon P \times X \to Z$ is continuous
	at $(p',x')$.
\end{lem}
\begin{proof}
Given a neighborhood $O$ of $\pi(p',x')$, choose a neighborhood $U$
of this point with $\overline U\subseteq O$. Take open neighborhoods
$V$ of $p'$ in $P$ and $W$ of $x'$ in $X$ with
$\pi((V\cap P')\times(W\cap X'))\subseteq U$.
For each $a\in V\cap P'$, continuity of $\lambda_a$ and density of $X'$
give $\pi(a,W)\subseteq\overline U$. For each $x\in W$, continuity of
$\rho_x$ and density of $P'$ now give $\pi(V,x)\subseteq\overline U$.
Thus $\pi(V\times W)\subseteq O$.
\end{proof}

\begin{lem} \label{l:extensions}
	Let $X$ and $P$ be Hausdorff spaces. In (iii) and (v) only the associative action law is required. Assume that
	\begin{itemize}
		\item [(i)] $S$ is a dense subset of $P$.
		\item [(ii)] $S$ is a semigroup w.r.t. the operation $w_S\colon S \times S \to S$.
		\item [(iii)] $\vartheta\colon S \times P \to P$ is a semigroup action with continuous translations.
		\item [(iv)] $m\colon P \times P \to P$ is a right continuous mapping which extends $w_S$ and $\vartheta$.
		\item [(v)] $\pi_S\colon S \times X \to X$ is a semigroup action with continuous translations.
		\item [(vi)]$\pi_P\colon P \times X \to X$ is a right continuous mapping which extends $\pi_S$.
	\end{itemize}

	Then we have:
	\begin{enumerate}
		\item $(P,m)$ is a right topological semigroup.
		\item $\pi_P$ satisfies $(pq)x=p(qx)$ for all $p,q\in P$ and $x\in X$. If $S$ has an identity $e$, then $e$ is also the identity of $P$, and $\pi_P$ is unital whenever $\pi_S$ is unital.
		\item If $X$ is regular and $\pi_S$ is continuous
		at $(s_0,x_0)$ with some $(s_0, x_0) \in S \times X$
		then $\pi_P$ remains continuous at $(s_0,x_0)$.
	\end{enumerate}
\end{lem}
\begin{proof}
Fix $a\in S$ and $x\in X$. The continuous maps $q\mapsto(aq)x$
and $q\mapsto a(qx)$ agree on $S$, hence on $P$. Now fix $q\in P$.
By right continuity the maps $p\mapsto(pq)x$ and $p\mapsto p(qx)$
are continuous and agree on $S$, hence on $P$.

	Applying this identity with $X=P$ and $\pi_P=m$ gives associativity of $m$. If $e$ is the identity of $S$, both $p\mapsto ep$ and $p\mapsto pe$ are continuous and agree with $\mathrm{id}_P$ on $S$. Thus $e$ is the identity of $P$. Its action on $X$ is the given map $\pi_S(e,\cdot)$.

For (3) apply Lemma~\ref{l:contpoints} with $P'=S$ and $X'=X$.
\end{proof}

\begin{prop} \label{p:semcompletion}
	Let $\xi$ be a compatible $T_2$-uniformity on a topological semigroup
	$S$  such that the left action $\nu\colon S \times S \to S$ is $(\xi,
	\xi)$-equiuniform. Identify $S$ with its image under the
	completion map $j\colon S \to \widehat{S}$. Then there exists a map $m\colon
	\widehat{S} \times \widehat{S} \to \widehat{S}$ such that
	$(\widehat{S},m)$ is a topological semigroup, $S$ is a
	subsemigroup of $\widehat{S}$ and the left action $m$ is
	$(\widehat{\xi},\widehat{\xi})$-equiuniform.
\end{prop}
\begin{proof}
	The natural homomorphism $$h_{\nu}\colon (S,\xi) \to
	\textrm{Unif}(S,S), \ s \mapsto \lambda_s$$ is uniform. Consider
	the uniform embedding
	$$\textrm{Unif}(S,S) \to \textrm{Unif}(\widehat{S},\widehat{S}), \quad f \mapsto \widehat{f}.$$

	Denote by $h$ the composition $h\colon S \to
	\textrm{Unif}(\widehat{S},\widehat{S})$. Since the uniform space
	$\textrm{Unif}(\widehat{S},\widehat{S})$ is complete there exists
	a unique uniform extension $\widehat{h}\colon \widehat{S} \to
	\textrm{Unif}(\widehat{S},\widehat{S})$ of $h$. Then the
	evaluation map $m\colon \widehat{S} \times \widehat{S} \to \widehat{S},
	\ m(t,p)=\widehat{h}(t)(p)$ is jointly continuous and extends the
original multiplication $\nu$ on $S$. The maps $(p,q,r)\mapsto(pq)r$
and $(p,q,r)\mapsto p(qr)$ are continuous on $\widehat S^3$ and agree
on the dense subset $S^3$. Thus $m$ is associative and $\widehat h$
is its left translation homomorphism. Since its values are uniform maps
and $\widehat h$ is uniform, $m$ is $(\widehat\xi,\widehat\xi)$-equiuniform.
\end{proof}

\begin{prop} \label{p:completion2}
	Let $\pi\colon S \times X \to X$ be a $(\xi,\U)$-equiuniform action, where $\xi$ and $\U$ are Hausdorff.
	The following extensions are uniquely determined, and the actions in (i)--(iii) are jointly continuous. For the extended actions, the action law means $(pq)x=p(qx)$. If $S$ is a monoid, its identity remains the identity in $\widehat S$ and $uS$, and the extended actions are unital.
	\bit
	\item [(i)] %
	There is an action $\widehat{\pi}\colon\widehat S\times\widehat X\to\widehat X$ which is $(\widehat\xi,\widehat\U)$-equiuniform and extends $\pi$.
	\item [(ii)]
	The action $\pi\colon S\times X_{fin}\to X_{fin}$ is $(\xi,\U_{fin})$-equiuniform.
	\item [(iii)]
	There is an action $\widehat{\pi}_u\colon\widehat S\times uX\to uX$ which is $(\widehat\xi,\U_u)$-equiuniform and extends $\widehat{\pi}$ via the natural embedding $\widehat X\hookrightarrow uX$.
	\item [(iv)] $u\colon S \to uS$ is a proper right topological semigroup
	compactification of $S$.

	\item [(v)] The action $\widehat{\pi}_u$ extends to a right continuous action $\pi^u_u\colon uS\times uX\to uX$ which is jointly continuous at every $(p,z)\in\widehat S\times uX$.

	\eit
\end{prop}
\begin{proof} (i) By Proposition \ref{p:semcompletion}
	we know that the left action is
	$(\widehat{\xi},\widehat{\xi})$-equiuniform on the topological
	semigroup $\widehat{S}$. Since $\textrm{Unif}(X,X) \to
	\textrm{Unif}(\widehat{X},\widehat{X}), f \mapsto \widehat{f}$ is
	a uniform embedding and $\textrm{Unif}(\widehat{X},\widehat{X})$
	is complete there exists a (unique) uniform map $\widehat{h}\colon
	\widehat{S} \to \textrm{Unif}(\widehat{X},\widehat{X})$ which
	extends the homomorphism $h=h_{\pi}\colon S \to \textrm{Unif}(X,X)$. In
	fact $\widehat{h}$ is a homomorphism because $h$ and $\widehat{h}$
	agree on the dense subsemigroup $S$ of $\widehat{S}$ and
	$\textrm{Unif}(\widehat{X},\widehat{X})$, $\widehat{S}$ are
	Hausdorff topological semigroups. This proves that the
	corresponding (evaluation) action $\widehat{\pi}$ is
	$(\widehat{\xi}, \widehat{\U})$-equiuniform. The action
	$\widehat{\pi}$ extends the original action $\pi$ because
	$\widehat{h}$ extends $h$.

	(ii) follows from Lemma~\ref{l:noteasy}(3).

	$(iii)$ Combine $(i)$ and $(ii)$ taking into account that $uX$ is
	the completion of $\U_{fin}$.

	Joint continuity in (i)--(iii) follows from Exercise~\ref{e:easy}(1).

	(iv)--(v) By (iii), for each $z\in uX$ the orbit map $\tilde z\colon\widehat S\to uX$, $t\mapsto tz$, is uniform. It therefore extends continuously to $u\widehat S$, which we identify with $uS$ by Lemma~\ref{l:facts}. Denote the extension by $\tilde z_u$.

	First apply this construction with $X=S$. Put $m(p,q)=\tilde q_u(p)$ for $p,q\in uS$. This map is right continuous and extends the action $\widehat S\times uS\to uS$ from (iii), hence also the multiplication on $\widehat S$. Lemma~\ref{l:extensions}(1), with $\widehat S$ dense in $uS$, gives associativity. The map $S\to uS$ is a topological embedding with dense image since $\xi$ is separated and compatible.

	For general $X$, put $\pi^u_u(p,z)=\tilde z_u(p)$. This map is right continuous and extends $\widehat\pi_u$. By Lemma~\ref{l:extensions}, part (2) gives the action law and part (3) gives joint continuity at every point of $\widehat S\times uX$. Uniqueness follows from right continuity and density of $\widehat S$ in $uS$. If $e$ is an identity in $S$, density and continuity first give the unit laws on $\widehat S$ and the identity action on $\widehat X$ and $uX$. Lemma~\ref{l:extensions}(2) then gives the unit laws on $uS$.
\end{proof}

\begin{cor} \label{c:str}
	Let $\xi$ be a separated right invariant uniformity on a semigroup $S$, and give $S$ the topology $top(\xi)$. Assume that all left translations are $\xi$-uniform. \ben
	\item \emph{(Kocak and Strauss \cite{KS})}
	$S \to uS$ is a right topological semigroup compactification of
	$S$.
	\item \emph{(Ferri and Strauss \cite{FS})}
	The multiplication $uS \times uS \to uS$ is jointly continuous at
	every $(p,z) \in \widehat{S} \times uS$. \een
\end{cor}
\begin{proof}
	The left action $S \times S \to S$ is
	$(\xi,\xi)$-equiuniform by Exercise~\ref{e:easy}(5). Now apply Proposition~\ref{p:completion2} with $X=S$ (see also \cite[Corollary~4.12]{Me-cs07}).
\end{proof}

\sk
\section{Uniform compactifiability of semigroups}

In this section all spaces are assumed Hausdorff.
The following theorem shows that a topological semigroup $S$ is
(left) compactifiable (Definition \ref{d:comp}) iff $S$ ``lives in natural monoids". Note that $S$ is left compactifiable if and only if the opposite semigroup $S^{op}$ is right compactifiable.
Conditions (1)--(3) concern compactifications and functions, (4)--(7) embeddings
into transformation monoids, and (8)--(10) uniformities and pseudometrics.

\begin{thm} \label{t:sem}
	Let $S$ be a topological semigroup. The following are equivalent:
	\ben
	\item $S$ is compactifiable;
	\item $\RUC(S)$ determines the topology of $S$;
	\item $S$ has a proper {\it dynamical compactification};
	\item $S^{op}$ (the opposite semigroup of $S$)
	is a topological subsemigroup of $\Theta(V)$ for some normed
	(equivalently, {\it Banach}) space $V$;
	\item $S^{op}$ is a topological subsemigroup of $\Theta(M,d)$ for some
	metric space $(M,d)$;
	\item $S$ is a topological subsemigroup of $C(Y,Y)$
	for some compact space $Y$;
	\item $S$ is a topological subsemigroup of $\rm{Unif}(Y,Y)$
	for some uniform space $(Y, \U)$;
	\item
	There exists a compatible right invariant uniformity $\U$ on $S$.
	\item
	There exists a compatible uniformity $\U$ on $S$ such that the
	right action of $S$ on $(S, \U)$ is equicontinuous;
	\item The topology of $S$ can be generated by
	a family $\{d_i\}_{i \in I}$ of right contractive pseudometrics on
	$S$.
	\een
	If $S$ is a monoid, the embeddings in \emph{(4)--(7)} may be chosen to preserve the identity.
\end{thm}
\begin{proof}
	(1) $\Leftrightarrow$ (2) follows from Remark~\ref{rf:MaxScomp}.

	(2) $\Leftrightarrow$ (3). Let $\beta\colon S\to K=S^{\RUC}$ be the greatest $S$-compactification of the left regular action. For each $q\in K$, the $S$-map $s\mapsto sq$ into $\overline{Sq}$ extends by maximality to an $S$-map $R_q\colon K\to K$. Put $pq=R_q(p)$. This product extends multiplication on $S$ via $\beta$ and is right continuous. Equivariance gives $(\beta(s)q)r=\beta(s)(qr)$, and density of $\beta(S)$ gives associativity. The associated action on $K$ is the original jointly continuous action. Thus $\beta$ is a dynamical compactification. It is proper precisely when $\RUC(S)$ determines the topology, and it dominates every dynamical compactification.

	(1) $\Rightarrow$ (4). Put $T=S^1$, with identity $e$. If $S$ has no identity, let $j\colon S\hookrightarrow K$ be a proper $S$-compactification. Then $K\sqcup\{e\}$ is a proper $T$-compactification of $T$: extend the given action by $s\cdot e=j(s)$ for $s\in S$ and let $e$ act identically. These formulas give a jointly continuous action since the new point is isolated in both sums.

	Apply Theorem~\ref{t:flows} to $(T,T)$ and take its canonical representation $(h,\a)$ on $V=\RUC(T)$. For $s\in T$ we have $h(s)^*\a(e)=\a(s)$. Since $A\mapsto A^*\a(e)$ is continuous from the strong operator topology to the weak-star topology and $\a$ is an embedding, $h\colon T\to\Theta(V)^{op}$ is a topological embedding. Restrict $h$ to $S$. When $S$ is a monoid, $T=S$ and $h(e)=\mathrm{id}_V$. The normed and Banach versions of (4) agree: contractions extend uniquely to the completion, and strong convergence there follows from convergence on the dense subspace and the common norm bound.

	(4) $\Rightarrow$ (5). Take $M=V$ with $d(x,y)=\|x-y\|$. The inclusion $\Theta(V)\hookrightarrow\Theta(M,d)$ preserves the identity and induces the strong operator topology.

	(4) $\Rightarrow$ (6) follows from the adjoint monoid embedding of Lemma~\ref{l:opp}.

	(6) $\Rightarrow$ (7). For compact $Y$ with its unique compatible uniformity, $C(Y,Y)=\textrm{Unif}(Y,Y)$ with the topology of uniform convergence.

	(7) $\Rightarrow$ (8) follows from Exercise~\ref{e:unif-eq}(2).

	(8) $\Rightarrow$ (9) follows from Lemma~\ref{l:rightinv}.

	(9) $\Rightarrow$ (10). Choose pseudometrics $d_i\leq 1$ generating $\U$ as in Remark~\ref{r:Weil}(1), and put $d_i^*(x,y)=\sup_{s\in S^1}d_i(xs,ys)$. Then $d_i\leq d_i^*$, and $tS^1\subseteq S^1$ gives right contractivity. Equicontinuity of the right translations at each $x$ shows that the $d_i^*$ generate the original topology.

	(10) $\Rightarrow$ (1). Let $\U$ be the compatible uniformity generated by the given pseudometrics. Since $d_i(sx,s_0x)\leq d_i(s,s_0)$ for all $x\in S$, the left regular action is $\U$-bounded. Theorem~\ref{t:flows}, (6) $\Rightarrow$ (1), gives compactifiability.

	(5) $\Rightarrow$ (10). Let $j\colon S^{op}\hookrightarrow\Theta(M,d)$ be the given embedding. The pseudometrics $\rho_m(s,t)=d(j(s)m,j(t)m)$, $m\in M$, generate the topology of $S$. Since $j(su)=j(u)j(s)$ and $j(u)$ is contractive, $\rho_m(su,tu)\leq\rho_m(s,t)$.
\end{proof}

\begin{cor} \label{c:mon}
	Each of the following semigroups is compactifiable: \ben
	\item
	$\Theta(X,d)^{op}$ for every
	metric space $(X,d)$. In particular, $\Theta(V)^{op}$ (endowed
	with SOT) for every normed space $V$.
	\item
	$\textrm{Unif}(Y,Y)$ for every uniform space $(Y, \U)$.
	\item
	$C(Y,Y)$ for every compact space $Y$.
	\item
	The multiplicative semigroup $B_V$ with the norm topology for every normed algebra $V$ (e.g., $V=L(E)$ for a normed space $E$). If $V$ is unital with $\|1_V\|=1$, then $B_V$ is a monoid.
	\item
	Let $G$ be a topological group and $\mathcal{U}_R$ its right
	uniformity. Then the completion $S:=(\widehat{G},
	\widehat{\mathcal{U}_R})$ is a topological semigroup and this
	semigroup is compactifiable. \een
\end{cor}
\begin{proof} Assertions (1)--(3) follow from Theorem~\ref{t:sem}(5), (7) and (6), respectively. For (4), the norm metric on $B_V$ is right contractive since $\|xs-ys\|\leq\|x-y\|\cdot\|s\|\leq\|x-y\|$ for $x,y,s\in B_V$. The same estimate gives left contractivity. Now apply Theorem~\ref{t:sem}(10).

	(5). The left regular action of $G$ is $(\mathcal{U}_R,\mathcal{U}_R)$-equiuniform by Exercise~\ref{e:easy}(5). By Proposition~\ref{p:semcompletion}, $\widehat G$ is a topological semigroup whose left regular action is equiuniform for $\widehat{\mathcal{U}_R}$. Theorem~\ref{t:samuel}(1) gives a proper $\widehat G$-compactification of $\widehat G$.
\end{proof}

For the topological semigroup structure on $(\widehat{G},\widehat{\mathcal{U}_R})$ extending multiplication on $G$, see also \cite[Proposition~10.12(a)]{RD} and Pestov \cite[Theorem~8.2.9]{Pe-nbook}. For an example of a right completion see \cite[Example~8.2.5]{Pe-nbook}.

\begin{remark} \label{r:results} \
	\ben
	\item
	For the existence of a proper $S$-compactification of $S$, it is
	necessary and sufficient that $S$ admit a compatible right invariant
	uniformity (Theorem~\ref{t:sem}(8)). The additional assumption on
	left translations in Corollary~\ref{c:str} is not needed here.
	\item
	By Corollary~\ref{c:mon}(1), $\Theta(E)^{op}$ is compactifiable for every normed space $E$. Example~\ref{ex:count}(6) gives a Banach space $E$ for which $\Theta(E)$ is not even semi-compactifiable. The opposite in Theorem~\ref{t:sem}(4) is therefore essential. For topologically involutive subsemigroups of $\Theta(E)$, see Proposition~\ref{c:inv}.
	\item
	The multiplicative monoid $(\R,\cdot)$ in Example~\ref{ex:count}(2) shows that Corollary~\ref{c:mon}(4) does not extend to the whole algebra $V$.
	\item Let $S$ be a compactifiable topological semigroup. The uniformity $\mathcal{U}_R(S)$ generated by all continuous right contractive pseudometrics on $S$ is the finest compatible right invariant uniformity, by Theorem~\ref{t:sem}(10) and Lemma~\ref{l:rightinv}. For each such $d$ and $a\in S$, the pseudometric $(x,y)\mapsto d(ax,ay)$ is again continuous and right contractive. Hence all left translations are $\mathcal{U}_R(S)$-uniform. As in the proof of Corollary~\ref{c:mon}(5), Exercise~\ref{e:easy}(5), Proposition~\ref{p:semcompletion} and Theorem~\ref{t:samuel}(1) show that the completion of $(S,\mathcal{U}_R(S))$ is a compactifiable topological semigroup.
	\een
\end{remark}

\begin{thm} \label{para}
	Let $G$ be a paratopological group. Then $G$ is compactifiable iff
	$G$ is a topological group.
\end{thm}
\begin{proof}
	If $G$ is compactifiable, choose the identity-preserving embedding $h\colon G\hookrightarrow C(K,K)$ from Theorem~\ref{t:sem}(6). Then $h(g)h(g^{-1})=h(g^{-1})h(g)=h(e)=\mathrm{id}_K$ for every $g\in G$. Thus $h$ embeds $G$ in the topological group $\Homeo(K)$ with its compact-open topology, so inversion on $G$ is continuous. Conversely, every Hausdorff topological group is compactifiable by Teleman's theorem (see Corollary~\ref{Tel}).
\end{proof}

\begin{remark} \label{r:notSemicompGr}
	It follows for instance that the Sorgenfrey line $\R_s$ (being a
	paratopological group) is not a compactifiable semigroup.
\end{remark}

\sk

Recall that a semigroup $S$ is said to be an {\it inverse
	semigroup} if for every $s \in S$ there exists a unique $s^* \in
S$ such that $ss^*s=s$ and $s^*ss^*=s^*$. {\it Topological inverse
	semigroup} will mean that the multiplication is continuous and in
addition the map $S \to S, \ s\mapsto s^*$ is continuous.

By an {\it involution} on a semigroup $S$ we mean a map $i \colon S\to
S$ such that $i(i(s))=s$ and $i(s_1s_2)=i(s_2)i(s_1)$. If $S$
admits a continuous involution then we say that $S$ is {\it
	topologically involutive}. A continuous involution is a topological isomorphism $S\to S^{op}$ whose square, as a map of the underlying space, is the identity. In a topological inverse semigroup the map $s\mapsto s^*$ is a continuous involution. On a commutative topological semigroup the identity map is a continuous involution, and on a topological group inversion is one.

\begin{prop} \label{c:inv}
	Let $S$ be a topological subsemigroup
	of $\Theta(E)$ for a normed space $E$. Suppose that $S$ is
	topologically involutive. Then $S$ is compactifiable.
\end{prop}
\begin{proof}
	The inclusion $S\hookrightarrow\Theta(E)$ induces an embedding $S^{op}\hookrightarrow\Theta(E)^{op}$. By Theorem~\ref{t:sem}(4), $S^{op}$ is compactifiable. The continuous involution gives a topological isomorphism $S\to S^{op}$, so $S$ is compactifiable.
\end{proof}

\sk

\section{Proximities and equivariant Smirnov's Theorem}

\sk
\subsection{Proximities and compactifications}
\label{sb:prox}

At the 1908 Rome Congress, F. Riesz axiomatized a relation between pairs of sets which he called \emph{Verkettung}.
The proximity considered here is due to V.A. Efremovich. We follow Naimpally and Warrack \cite{NW}.

\begin{defin}\label{df:prx}  \index[t]{proximity relation}
	Let $X$ be a nonempty set and $\delta$ be a relation in the set of all
	its subsets. We write $A \delta B$ if $A$ and $B$ are
	$ \delta$-related and
	$A \rem B$ if not. The relation $\dl$
	will be called a \emph{proximity} on $X$ provided that the
	following conditions are satisfied:
	\bit
	\item [(P1)]
	$A \cap B \neq \emptyset$ implies $A \delta B$.

	\item [(P2)]
	$A \delta B$ implies $B \delta A$;

	\item [(P3)]
	$A \delta B$ implies $A \neq \emptyset$;
	\item [(P4)]
	$A \delta (B\cup C)$ iff $A \delta B$ or $A \delta C$;

	\item [(P5)]
	If $A \rem B$ then there exists $C \subset X$ such that
	$A \rem C$ and $(X \backslash C) \rem B$.
	\eit

\end{defin}

A pair $(X, \delta)$ is called a \emph{proximity space}. %
Two sets
$A,B \subset
X$ are \emph{near} (or \emph{proximal}) in $(X, \delta)$ if $A \delta B$ and
\emph{remote} (or, \emph{far}) if $A \~dl B$.
Every proximity space $(X,\dl)$ induces a topology
$\tau:=top(\dl)$ on $X$ by the closure operator:
$$
\cl_{\dl}(A):=\{x \in X: \ x\dl A\}.
$$
The topology $top(\dl)$ is Hausdorff iff the following condition
is satisfied

\sk

\nt (P6) If $x, y \in X$ and $x \dl y$ then $x=y$.

\sk

Every (separated) proximity space $(X,\dl)$ is completely regular
(resp., Tychonoff)
\wrt the topology $top(\dl)$ (can be derived from Remark
\ref{r:unifOFprox}).

Let $(X, \tau)$ be a topological  space. A proximity $\dl$ of $X$
is called \emph{continuous} (or, more precisely,
$\tau$-\emph{continuous proximity}) if $top(\dl) \subset \tau$.
In the case of $top(\dl) = \tau,$
we say that $\dl$
is a \emph{compatible} proximity on the topological space $(X,\tau).$

We say a subset $A \subset X$ is \emph{strongly contained} in $B \subset X$ \wrt $\dl$,
if $A \~dl (X\setminus B)$ and write: $A \Subset B.$
A finite cover $\slv{\A}=\{A_i\}_{i=1}^n$ is called a
\emph{$\dl$-cover} \iff there exists another finite cover
$\slv{B}=\{B_i\}_{i=1}^n$, such that $B_i \Subset A_i$ for every
$i=1,...,n$.

\begin{lem} \label{l:prox-prop2} \
	\ben
	\item
	In Definition \ref{df:prx} one can replace \emph{(P5)} by one of the
	following axioms:
	\bit \item [(P5.a)]
	If $A \rem B$ then there exist $C,D \subset X$ such that $C \cup
	D=X$ and $A \rem C$, $B \rem D$.
	\item [(P5.b)]
	If $A \~dl B$ then there exist subsets $A_1$ and $B_1$ of $X$ such that $A
	\Subset A_1, \ B\Subset B_1$ and $ A_1 \cap B_1 = \emptyset.$
	\item [(P5.c)]
	If $A \~dl B$ then there exist subsets $A_1$ and $B_1$ of $X$ such that $A
	\Subset A_1, \ B\Subset B_1$ and $ A_1 \~dl B_1.$
	\eit
	\een
\end{lem}

\sk
\nt\textbf{Uniformities and proximities.}\enspace
We first describe the proximity induced by a uniformity.
\begin{defin} \label{d:ind-un}
	Let $\mathcal{U}$ be a uniformity on $X.$ Then the corresponding relation $\dl_{\mathcal{U}}$ defined
	by \label{l:prox_for_unif}
	$$
	A\dl_{\mathcal{U}}B \Longleftrightarrow
	\eps \cap (A\times B)\!=\emptyset \ \ \ \forall\eps \in \mathcal{U}
	$$
	is a proximity on $X$ which is called the \emph{proximity induced by the uniformity
		$\mathcal{U}.$}

\end{defin}

Always, $top(\mathcal{U})=top(\dl_{\mathcal{U}})$. Proximity $\dl_{\mathcal{U}}$ is
Hausdorff iff $\mathcal{U}$ is Hausdorff.

Conversely, every proximity $\dl$ on a set $X$ is induced by a unique totally bounded uniformity
$\mathcal{U}_{\dl}$, and $top(\mathcal{U}_{\dl})=top(\dl)$.
For Hausdorff proximities see \cite{Eng}, and for the general case see \cite{Gal,AF}.
\begin{remark} \label{r:unifOFprox}

	Let $(X,\dl)$ be a proximity space.
	The collection $\slv{B}$ of all sets $V$ of the form:
	$$
	V:=\bigcup_{i=1}^k (A_i \times A_i),
	$$
	where $\{A_i\}_{i=1}^k$ is a $\dl$-cover of $X$,
	defines a base of the uniformity $\mathcal{U}_{\dl}.$
	We call $\mathcal{U}_{\dl}$ the \emph{induced uniformity} of $\dl$.
	In particular, $\dl_{\mathcal{U}_{\dl}}=\dl$ and $top(\mathcal{U}_{\dl})=top(\dl)$.
\end{remark}

\begin{example} \label{ex:metr_prox}
	Let $(X,d)$ be a metric space. The corresponding proximity
	on $X$
	is defined as follows
	$$
	A \dl_d B \Longleftrightarrow d(A,B)=0.
	$$

\end{example}

\begin{example} \label{ex:gr_prox}
	Let $H$ be a subgroup of a topological group $G$.
	The right uniformity $\mathcal{U}_R$ on $G/H$ (Example~\ref{e:gr-unif})
	induces the compatible proximity
	$$
	A \dl_R B \Longleftrightarrow
	\forall \ U \in N_e(G): \ UA \cap B \!= \emptyset.
	$$
	This proximity is separated iff $H$ is closed in $G$.
\end{example}

\begin{example} \label{e:max} \
	\ben
	\item
	Let $X$ be a Tychonoff space. The relation $\dl_{\beta}$
	defined by
	$$
	A \dl_\beta B \Leftrightarrow
	\nexists f \in C(X) \text{ such that } f|_A=0 \text{ and } f|_B=1
	$$
	is the proximity induced by the greatest compatible uniformity on $X$.
	The unique totally bounded uniformity inducing $\dl_\beta$ is the pullback of the compact
	uniformity of $\beta X$ under the Stone-Cech compactification $\beta\colon X\to\beta X$.
	\item A Hausdorff
	topological space $X$ is normal iff the relation
	$$
	A \delta_n B \quad \text{iff} \quad
	cl(A) \cap cl(B) \neq \emptyset
	$$
	defines a proximity relation on the set $X$.

	\item
	Let $Y$ be a compact Hausdorff space. Then there exists a unique compatible proximity
	on the space $Y$ defined by
	$$
	A \dl B \Longleftrightarrow cl(A) \cap cl(B) \neq
	\emptyset.
	$$

	\een
\end{example}

\sk
\nt\textbf{Proximity mappings.}\par\nopagebreak
\begin{defin} \label{df:pr_cont} \cite[Definition 4.1]{NW}
	\ Let $(X,\dl_1)$ and $(Y,\dl_2)$ be two proximity spaces. A mapping
	$f: X \to Y$ is called a \emph{proximity mapping}
	if one of the following equivalent conditions is satisfied:

	\bit
	\item [(C1)]
	$A \dl_1 B$ $\To$ $f(A)\dl_2 f(B).$
	\item [(C2)]
	$C \~dl_2 D \To f\obr(C) \~dl_1 f\obr(D)$.
	\item [(C3)] $C \Subset D \To f\obr (C) \Subset f\obr(D).$
	\eit
\end{defin}

\begin{fact} \label{th:prox_etnd} \
	\ben
	\item
	$f\colon (X,\dl_1)\to (Y,\dl_2)$ is a proximity mapping \iff it is
	uniformly continuous \wrt the uniformities $\mathcal{U}_{\dl_1}$ and
	$\mathcal{U}_{\dl_2}.$
	\item
	In a proximity space $(X,\dl),$ $A \bar{\dl} B$ \iff there
	exists a proximity mapping $f\colon X \to [0,1]$ such that $f|_A=0$ and $f|_B=1$.
	\item
	Let $A$ be any subspace of a proximity space $(X,\dl)$ and
	let $f\colon A\to [a,b]$ be a proximity mapping. Then $f$ can be
	extended to a proximity mapping $\overline{f}\colon X \to [a,b].$
	\een
\end{fact}

\begin{remark} \label{r:init-prox}
	Let $(Y,\dl)$ be a proximity space and $f\colon X \to Y$ an arbitrary mapping.
	Define a relation $\xi$ on $\mathcal P(X)$ by
	$$
	A \xi B \Longleftrightarrow f(A) \dl f(B)
	$$
	We order proximities by refinement, writing $\delta_1\leq\delta_2$ if $\delta_2\subseteq\delta_1$ as nearness relations.
	Then $\dl_f:=\xi$ is the coarsest proximity on $X$ making $f$ a proximity mapping.
	Indeed, every proximity $\eta$ with this property satisfies $\eta\subseteq\dl_f$.
	We call $\dl_f$ the \emph{initial proximity}. It is induced by the initial uniformity
	$(\mathcal{U}_{\dl})_f$ on $X$.
\end{remark}

\sk
\nt\textbf{Smirnov's theorem.}\enspace
Let $\a: X \to Y$ be a compactification. Denote by $\dl_{\a}$ the
corresponding initial proximity on $X$ defined via the canonical
admissible proximity $\dl_Y$ of $Y$. More precisely for subsets
$A,B$ of $X$ we define $A \bar{\dl_{\a}} B$ if $\a(A)
\overline{\dl}_Y  \a (B)$, i.e., if
$cl(\alpha(A)) \cap cl(\alpha(B))=\emptyset$.

Conversely, every continuous proximity $\dl$ on a topological space $X$ induces a continuous
totally bounded uniformity $\mathcal{U}_{\dl}$ (Remark~\ref{r:unifOFprox}).
Taking the completion of the associated Hausdorff quotient gives the \emph{Smirnov compactification}
$c_{\dl}$ of $X$. It is equivalent to the Samuel compactification for $\mathcal{U}_{\dl}$
(Lemma~\ref{f:gal} and Remark~\ref{r:gal}).
The classical theorem of Smirnov concerns proper compactifications and compatible separated proximities
(see \cite{Smirnov52,Eng,NW}). The general form below is stated in \cite[Theorem~3.20]{GM-prox10},
where it is attributed to G\'al \cite{Gal}.

\begin{thm} \label{th:Sm.thm}
	\emph{(Smirnov's theorem, general form)}
	Let $X$ be a nonempty topological space. The assignment $\alpha\mapsto\dl_\alpha$ gives an
	order preserving bijection between the equivalence classes of compactifications of $X$ and the
	continuous proximities on $X$. More precisely,
	$\alpha_2\preceq\alpha_1$ iff $\dl_{\alpha_1}\subseteq\dl_{\alpha_2}$ as nearness relations.
	The map $c_\dl$ is injective iff $\dl$ is separated, and proper iff $\dl$ is separated
	and compatible with the given topology of $X$.
\end{thm}
\begin{proof}
	The bijection and the assertions about $c_\dl$ follow from Remark~\ref{r:unifOFprox} and Lemma~\ref{f:gal}.
	A factor map carries intersecting closures to intersecting closures. Conversely, if
	$\dl_{\alpha_1}\subseteq\dl_{\alpha_2}$, the identity on $X$ is a proximity mapping from
	$(X,\dl_{\alpha_1})$ to $(X,\dl_{\alpha_2})$. By Fact~\ref{th:prox_etnd}(1) it induces a uniformly
	continuous map of the associated Hausdorff quotients, which extends to a factor map of their completions.
\end{proof}

\sk
\subsection{Actions and proximities}\label{sb:equnif}

Recall from Subsection~\ref{s:SemActIntro} that
$U^{-1}A=\{x\in X:Ux\cap A\ne\emptyset\}$ for $U\subseteq S$ and $A\subseteq X$.

\begin{prop} \label{p:equiun}
	Let $(X,\U)$ be a uniform space and $\pi\colon S \times X \to X$ be a continuous action. Then
	the following conditions are equivalent:
	\ben
	\item
	$\U$ is an equiuniformity;
	\item $\U$ is saturated and the corresponding homomorphism
	$$
	h_{\pi}\colon S \to Unif(X,X), \ \ s\mapsto \tilde{s}
	$$
	is continuous for the topology of uniform convergence.
	\item
	For every $ \eps \in \U \text { and } s_0 \in S,$ there exist
	$\dl \in \U \text{ and } U \in N_{s_0}(S),$
	such that if $(x,y) \in \dl,$ then $(s_1x,s_2y) \in \eps \ \  \forall s_1,s_2 \in U;$

	\item
	For every $ \eps \in \U \text { and } s_0 \in S,$ there exist
	$\eps' \in \U \text { and } U \in N_{s_0}(S),$
	such that if $A$ and $B$ are subsets in $X$ with the property
	$(A\times B) \cap \eps = \emptyset,$ then
	$(U^{-1}A \times U^{-1}B) \cap \eps' =\emptyset$
	(that is if $A$ and $B$ are $\eps$-far then $U^{-1}A$
	and $U^{-1}B$ are $\eps'$-far.)
	\een
\end{prop}
\begin{proof}
(1) and (2) are equivalent by Definition~\ref{d:equiun}.

(1) $\Rightarrow$ (3). Fix $\eps\in\U$ and $s_0\in S$.
Choose a symmetric $D\in\U$ with $D^3\subseteq\eps$.
By saturation choose $\dl\in\U$ with $(s_0x,s_0y)\in D$ for $(x,y)\in\dl$.
By boundedness choose $U\in N_{s_0}(S)$ with $(sz,s_0z)\in D$
for $s\in U$ and $z\in X$. Passing from $s_1x$ to $s_2y$ through $s_0x,s_0y$ gives
\begin{equation}\label{fr:prx.unif}
 (x,y)\in\dl\ \Longrightarrow\ (s_1x,s_2y)\in\eps\qquad(s_1,s_2\in U).
\end{equation}
Conversely, taking $s_1=s_2=s_0$ gives saturation, and taking $y=x$, $s_1=s_0$
gives boundedness.

(3) $\Rightarrow$ (4). Put $\eps'=\dl$. By \eqref{fr:prx.unif} a pair in
$(U^{-1}A\times U^{-1}B)\cap\dl$ would give a pair in $(A\times B)\cap\eps$.

(4) $\Rightarrow$ (3). Given $\eps,s_0$, take $\eps',U$ as in (4).
For $(x,y)\in\eps'$ and $s_1,s_2\in U$ put $A=\{s_1x\}$ and $B=\{s_2y\}$.
Since $x\in U^{-1}A$ and $y\in U^{-1}B$, (4) gives $(s_1x,s_2y)\in\eps$.
\end{proof}

\begin{defin} \label{d:semcase}
	Let $X$ be an $S$-space.
	\ben \item
	The
	subsets $A, B$ of $X$ are \emph{$\pi$-disjoint at $s_0 \in S$}
	if there exists $U \in N_{s_0}(S)$ such that $U\obr A \cap U\obr B =
	\emptyset.$
	If this condition holds for every $s_0 \in S$
	then we simply say: \emph{$\pi$-disjoint sets.}
	Notation: $A \overline{\triangle}_{\pi} B$.
	\item
	We write $A {\triangle}_{\pi} B$
	if $A$ and $B$ are not $\pi$-disjoint. %
	\item
	We write $A\ll_{\pi} B$ if sets
	$A$ and $B^c$ are $\pi$-disjoint (where $B^c:=X \setminus
	B$).
	\een
\end{defin}

\begin{lem} \label{l:propOF} \
	\ben
	\item $A {\triangle}_{\pi} B$ iff there exists $s_0 \in S$ such
	that for every neighborhood $U$ of $s_0$ one may choose $x_0 \in
	X$ such that $Ux_0 \cap A \neq \emptyset$ and $Ux_0 \cap B \neq
	\emptyset$.
	\item
	Let $S$ be a monoid and $A \cap B \neq \emptyset$. Then $A {\triangle}_{\pi}
	B$. Hence $\pi$-disjoint subsets are disjoint.

	\item If $S$ is discrete and $A$ and $B$ are disjoint
	then they are $\pi$-disjoint. If in addition $S$ is a
	monoid then the converse is also true.
	\item
	$A {\triangle}_{\pi} B$ iff $B {\triangle}_{\pi} A$;
	\item
	$\emptyset \overline{\triangle}_{\pi} X$;
	\item
	$A {\triangle}_{\pi} (B\cup C)$ iff $A {\triangle}_{\pi} B$ or $A {\triangle}_{\pi} C$;

	\item For an action of a topological group $G$, the relation $\triangle_{\pi}$ is a proximity on $X$.
	As $U$ ranges over $N_e(G)$, the sets
	$$
	\tilde{U}:=\{(u_1x,u_2x) \in X^2: u_1,u_2 \in U, x \in X\}
	$$
	form a base of a uniformity $\U_{\pi}$ on $X$ with $\dl_{\U_{\pi}}=\triangle_{\pi}$.
	This uniformity need not be compatible with the topology of $X$.

	\item
	$A\ll_{\pi} B$ iff for every $s_0 \in S$
	there exists $U \in N_{s_0}(S)$ such that $s^{-1}A \subset t^{-1}B$ for every $s,t \in U$.
	Equivalently, for every $s_0\in S$ some $U\in N_{s_0}(S)$ satisfies
	$U \obr A \subset U \star B$, where $U \star B:=\bigcap_{u\in U}u^{-1}B$.
	\een
\end{lem}
\begin{proof}
	For (2) use $ex=x$ at $s_0=e$. For (3) take $U=\{s_0\}$ and apply (2) for the converse.
	For (6), if $A$ is $\pi$-disjoint from both $B$ and $C$, intersect the two witnessing neighborhoods
	at each $s_0$ and use $U^{-1}(B\cup C)=U^{-1}B\cup U^{-1}C$.
	For (7), $\tilde U=\{(y,gy):y\in X,\ g\in UU^{-1}\}$. These sets contain the diagonal and are symmetric.
	For symmetric $V\in N_e(G)$ with $V^4\subseteq U$ we have $\tilde V\circ\tilde V\subseteq\tilde U$,
	so they form a uniform base. Since $\widetilde{Us_0}=\tilde U$ for each $s_0\in G$,
	$A$ and $B$ are $\pi$-disjoint iff $(A\times B)\cap\tilde U=\emptyset$ for some $U\in N_e(G)$.
\end{proof}

The following definition is a generalized version of Smirnov's
concept from \cite{AS}.

\begin{defin} \label{S-proxi}

	Let $X$ be an $S$-space where $S$ is a topological semigroup.
	Assume that $\delta$ is a
	proximity on $X$. We say that
	$\delta$ is an \emph{$S$-proximity} if for every pair $A
	\bar{\delta} B$ of $\dl$-far subsets $A, B$ in $X$ and every $s_0
	\in S$ there exists a nbd $U \in N_{s_0}$ such that $U^{-1}A \~dl
	U^{-1}B$.
\end{defin}

If $S$ is discrete then this condition simply means that the
translations $\tilde{s}\colon X \to X$ are $\delta$-proximity mappings
(see Definition \ref{df:pr_cont}).

\begin{prop} \label{equiun->S-prox}
	Let $\U$ be an equiuniformity on an $S$-space $X$. Then $\dl_{\U}$
	is an $S$-proximity. %
\end{prop}
\begin{proof}
	Let $A \~dl_{\U} B,$ i.e. by Definition \ref{d:ind-un}
	there exists an entourage $\eps \in \U$,
	such that  $(A \times B) \cap \eps = \emptyset$.
	The action on $(X,top(\U))$ is jointly continuous by Exercise~\ref{e:easy}(1).
	For each $s_0\in S$, Proposition~\ref{p:equiun}(4) gives $\eps'\in\U$ and a neighborhood
	$U$ of $s_0$ such that $U^{-1}A$ and $U^{-1}B$ are $\eps'$-far. Hence $U^{-1}A\~dl_{\U} U^{-1}B$.
\end{proof}

\begin{prop} \label{p:Sprx_Scomp} \
	\ben
	\item
	Let $\a\colon X \to Y$ be an $S$-compactification. The initial proximity $\dl_{\a}$ is
	a continuous $S$-proximity on $X$.
	\item
	For every compact Hausdorff $S$-space $Y$ with a jointly continuous action,
	the canonical proximity $\dl_Y$
	is an $S$-proximity. \een
\end{prop}
\begin{proof} (1) The action on $Y$ is jointly continuous by Definition~\ref{d:comp}(2).
	By Exercise~\ref{e:easy}(3) its unique compatible uniformity $\U$ is equiuniform.
	Equivariance of $\a$ makes the initial uniformity $\U_{\a}$ equiuniform,
	and continuity of $\a$ makes $\U_{\a}$ continuous for the given topology of $X$.
	By Proposition~\ref{equiun->S-prox} and Remark~\ref{r:init-prox},
	its induced proximity $\dl_{\U_{\a}}=\dl_{\a}$ is a continuous $S$-proximity.

	(2) Apply (1) to the identity map of $Y$.
\end{proof}

\subsection{Generalized Smirnov's theorem}

\begin{lem} \label{l:transl}
	Let $X$ be an $S$-space and $\delta$ be a proximity on $X$.
	The following are equivalent :
	\ben
	\item $\delta$ is an $S$-proximity on $X$ (for every pair $A
	\bar{\delta} B$ of $\dl$-far subsets $A, B$ in $X$ and every $s_0
	\in S$ there exists $U \in N_{s_0}$ such that $U^{-1}A \~dl
	U^{-1}B$).
	\item
	The following two conditions are satisfied:
	\bit
	\item [(i)]
	every $s$-translation $\tilde{s}\colon X \to X$
	is a proximity mapping.
	\item [(ii)]
	for every pair $A \bar{\delta} B$ of
	$\dl$-far subsets $A, B$ in $X$ we have $A
	\overline{\triangle}_{\pi} B$ (that is for every $s_0 \in S$ there
	exists $U \in N_{s_0}$ such that $ U^{-1}A \cap U^{-1}B=\emptyset$).
	\eit
	\item \label{prop:Sprox->Sunif}
	The induced uniformity $\U_{\dl}$ is an equiuniformity on $X$.
	\een
\end{lem}

\begin{proof}
	$(1)\Rightarrow(2)$. For $A\~dl B$ and $s_0\in S$, take $U\in N_{s_0}(S)$ as in (1).
	Since $s_0\in U$, we have $s_0^{-1}A\~dl s_0^{-1}B$, which gives (i) by Definition~\ref{df:pr_cont}.
	Also $U^{-1}A\cap U^{-1}B=\emptyset$ by (P1), giving (ii).

	$(2)\Rightarrow(3)$. Consider the induced totally bounded uniformity $\U_\delta$.
	By (i) and Fact~\ref{th:prox_etnd}(1), every translation is $\U_\delta$-uniform, so the action is saturated.
	To prove boundedness, fix $\eps\in\U_\delta$ and $s_0\in S$.
	By Remark~\ref{r:unifOFprox} (see also \cite[Theorem~8.4.8]{Eng}), choose finite covers
	$\{A_i\}_{i=1}^n$ and $\{B_i\}_{i=1}^n$ of $X$ with $B_i\Subset A_i$ and $\bigcup_{i=1}^n A_i\times A_i\subseteq\eps$.
	For each $i$, (ii) gives $V_i\in N_{s_0}(S)$ with $V_i^{-1}B_i\cap V_i^{-1}(X\setminus A_i)=\emptyset$.
	Put $V=\bigcap_{i=1}^n V_i$.

	For $x\in X$ choose $i$ with $s_0x\in B_i$. Then $vx\in A_i$ for every $v\in V$.
	Thus $(s_0x,vx)\in A_i\times A_i\subseteq\eps$, as required.

	$(3)\Rightarrow(1)$ follows from Proposition~\ref{equiun->S-prox} and $\dl_{\U_\delta}=\delta$.
\end{proof}

\begin{thm} \label{S:Smirnov}\label{p:Sprx_SmrnComp} \emph{(Smirnov's theorem for semigroup
		actions)}

	Let $S$ be a topological semigroup and let $\pi\colon S\times X\to X$ be a separately continuous action on a nonempty space $X$.
	Under the correspondence of Theorem~\ref{th:Sm.thm}, the $S$-compactifications of $X$,
	up to equivalence, correspond to the continuous $S$-proximities on $X$.
	The action on the compact target of an $S$-compactification is jointly continuous.
\end{thm}

\begin{proof}
	By Proposition~\ref{p:Sprx_Scomp}(1), each $S$-compactification $\a$ induces a continuous $S$-proximity $\dl_{\a}$.
Conversely, let $\dl$ be a continuous $S$-proximity on $X$. The induced
uniformity $\U_{\dl}$ is continuous and totally bounded, and by
Lemma~\ref{l:transl} it is equiuniform. Thus the Smirnov compactification
$\a_{\dl}=u_{(X,\U_{\dl})}\colon X\to u_{\dl}X$ is an $S$-compactification
by Theorem~\ref{t:samuel}(1). The extended translations are unique by density.
\end{proof}

\sk

A bounded function $f\colon X\to\R$ \emph{weakly separates} $A,B\subset X$ if
$F:=cl(f(A))$ and $H:=cl(f(B))$ are disjoint. It \emph{separates} $A$ and $B$ if
$f|_A=a$ and $f|_B=b$ for distinct $a,b\in\R$.
If $f\in C_\pi(X)$ and $\phi\colon\R\to\R$ is uniformly continuous, then $\phi\circ f\in C_\pi(X)$.
Thus weak separation by $C_\pi(X)$ is equivalent to separation with $a=0$ and $b=1$.
Indeed, when $F$ and $H$ are nonempty and disjoint, they are compact and $d(F,H)>0$.
The Lipschitz function $\phi(t)=\min\{1,d(t,F)/d(F,H)\}$ is zero on $F$ and one on $H$.
If either set is empty, a constant function suffices.

\begin{lem} \label{l:funct-sep}
	If $C_{\pi}(X)$ (weakly) separates sets $A$ and $B$ in $X,$ then
	$cl(A)$ and $cl(B)$ are $\pi$-disjoint. In particular,
	if a $\pi$-uniform function separates $A$ and $X \setminus B,$
	then $cl(A)\ll_{\pi} int(B)$.
\end{lem}
\begin{proof}
	Choose $f\in C_\pi(X)$ with $f|_A=0$ and $f|_B=1$. By continuity the same values hold
	on $cl(A)$ and $cl(B)$, respectively. For each $s_0\in S$, $\pi$-uniformity gives a neighborhood
	$V$ of $s_0$ such that $|f(v'x)-f(v''x)|<1$ for all $v',v''\in V$ and $x\in X$.
	Hence no $Vx$ meets both closures, so they are $\pi$-disjoint by Lemma~\ref{l:propOF}(1).
	Applying this to $A$ and $X\setminus B$ gives the last assertion, since $X\setminus cl(X\setminus B)=int(B)$.
\end{proof}

\begin{lem} \label{l:pi-disjNecess}
		Let $A,B$ be subsets in a $G$-space $X$.
		If $C_{\pi}(X)$ (weakly) separates $A, B$ then there exist sequences
	$U_n \in N_e$, $O_n \in N_A$, $O_n' \in N_B$ such that
	$$
	\forall n \in \N \ \ \ cl(U_n O_n) \subset O_{n+1}, \ \ cl(U_n O_n') \subset O_{n+1}', \ \  O_n \cap O_n' = \emptyset.
	$$
	In particular, there exist $U \in N_e$, $O \in N_A$, $O' \in N_B$ such that
	$$
	cl(UO) \cap cl(UO') = \emptyset.
	$$
\end{lem}
\begin{proof}
	Choose $f\in C_\pi(X)$ with $f|_A=0$ and $f|_B=1$. Take $0<r_1<r_2<\cdots<1/2$
	and put $O_n=\{f<r_n\}$ and $O'_n=\{f>1-r_n\}$. For each $n$ choose $U_n\in N_e(G)$
	so that $|f(ux)-f(x)|<(r_{n+1}-r_n)/2$ for all $u\in U_n$ and $x\in X$.
	Writing $m_n=(r_n+r_{n+1})/2$, we get $cl(U_n O_n)\subseteq\{f\le m_n\}\subseteq O_{n+1}$
	and $cl(U_n O'_n)\subseteq\{f\ge 1-m_n\}\subseteq O'_{n+1}$.
	Since $O_n\cap O'_n=\emptyset$ for every $n$, the last assertion follows by taking
	$U=U_1$, $O=O_1$ and $O'=O'_1$.
\end{proof}

\sk
\section{Equivariant normality of (semi)group actions}

In this section we study $S$-normality by means of $S$-proximities.
Except where stated otherwise, $S$ is a topological monoid with identity $e$ and $ex=x$ for all $x\in X$.
For jointly continuous actions see \cite[Sections~6--8]{GM-prox10}.

First recall that the topological normality condition can be
reformulated in terms of proximity spaces. Namely, a Hausdorff
topological space is normal iff the relation
$$
A \delta_n B \quad \text{iff} \quad
cl(A) \cap cl(B) \neq \emptyset
$$
defines a proximity relation on $X$. Moreover then this proximity
is exactly the proximity of the Stone-Cech compactification (Example \ref{e:max})
of $X$
(compare Theorem \ref{th:S_norm} below).

\begin{defin}\label{df:S_norm} Let $S$ be a monoid.
	An $S$-space $X$ is \emph{$S$-normal} (or, \emph{equinormal}) if for every pair $A,B \subseteq X$
	of closed $\pi$-disjoint subsets, there are open disjoint nbds
	$O_A \in N_A(X)$ and $O_B \in N_B(X),$ such that $A \ll_{\pi} O_A$ and $B \ll_{\pi} O_B.$
\end{defin}

If $S$ is discrete then $S$-normality is equivalent to the usual
(topological) normality of $X$.

For group actions, Ball and Hagler give an equivalent formulation \cite[Sections~9--10]{BH96}.
For monoids their disjointness condition compares $s_0x$ with $sx$ for $s$ near $s_0$,
whereas Definition~\ref{d:semcase} compares $sx$ with $tx$ for all $s,t$ in one nbd of $s_0$
(see Example~\ref{normal-not-tychonoff}).

\begin{thm} \label{th:S_norm}
	Let $\pi\colon S\times X\to X$ be a separately continuous monoidal action on a nonempty space.
	The following are equivalent. \ben
	\item
	$X$ is $S$-normal. \index[t]{$G$-normal, $S$-normal}
	\item
	The relation
	$A \delta_{\pi} B  \Leftrightarrow cl(A) \triangle_{\pi} cl(B)$
	defines an
	$S$-proximity on the set $X$.
	\footnote{recall that $cl(A) \triangle_{\pi} cl(B)$ means by Definition \ref{d:semcase}
		that there exists $s_0 \in S$ such that for every neighborhood $U$ of $s_0$ we
		have $U^{-1}cl(A) \cap U^{-1}cl(B) \neq \emptyset$.}

	\item $C_{\pi}(X)$ separates closed $\pi$-disjoint subsets
	in $X$.

	\item
	For every pair $A,B \subseteq X$ of closed $\pi$-disjoint subsets,
	there are open $\pi$-disjoint nbds $O_A \in N_A(X)$ and $O_B \in
	N_B(X),$ such that $A \ll_{\pi} O_A$ and $B \ll_{\pi} O_B.$

	\item (\emph{Urysohn's Small Lemma for $S$-spaces})
	For every closed subset $A$ and its open nbd $O$ such that $A
	\ll_{\pi} O$ there exists an open nbd $O_1$ of $A$ such that $A
	\ll_{\pi} O_1$ and $cl(O_1) \ll_{\pi} O$.

	\een

	Furthermore, if one of these equivalent conditions is satisfied
	then $\delta_{\pi}=\beta_{\pi}$, the greatest continuous
	$S$-proximity on the space $X$.
\end{thm}
\begin{proof}
	(1) $\Rightarrow$ (2):
	\ The axioms $(P1)-(P4)$ of Definition \ref{df:prx} easily follow
	from Lemma \ref{l:propOF} (namely by the assertions (2), (4), (5)
	and (6)). For (P1) use $ex=x$.
	By Lemma \ref{l:prox-prop2} instead of (P5) it suffices to check
	(P5.b). This directly follows by the definition of $S$-normality
	because if $C$ is closed and $O$ is its open nbd then $C \ll_{\pi}
	O$ \iff $C \Subset O$ \wrt $\delta_{\pi}$.

	Now we check that $\delta_{\pi}$ is an $S$-proximity. By Lemma
	\ref{l:transl} we have to show

	\bit
	\item [(i)]
	every $s$-translation $\tilde{s}\colon X \to X$
	is a $\delta_{\pi}$-proximity mapping.
	\item [(ii)]
	for every pair $A \bar{\delta_{\pi}} B$ of
	$\delta_{\pi}$-far subsets $A, B$ in $X$ we have $A
	\overline{\triangle}_{\pi} B$.
	\eit

	For (i), let $C\,\bar\delta_\pi\,D$, fix $t,s_0\in S$, and choose a nbd $W$ of $ts_0$
	with $W^{-1}cl(C)\cap W^{-1}cl(D)=\emptyset$. Choose $U\in N_{s_0}(S)$ with $tU\subseteq W$.
	Since $cl(t^{-1}C)\subseteq t^{-1}cl(C)$ and likewise for $D$, we obtain
	$U^{-1}cl(t^{-1}C)\cap U^{-1}cl(t^{-1}D)=\emptyset$. Now apply Definition~\ref{df:pr_cont} (C2).

	If $A \bar{\delta}_{\pi} B$ then $cl(A) \overline{\triangle}_{\pi}
	cl(B)$. Hence necessarily $A \overline{\triangle}_{\pi} B$. This
	means that $\delta_{\pi}$ is an $S$-proximity.

	(2) $\Rightarrow$ (3):
	We show first that $\delta_{\pi}$ is a continuous proximity on
	the space $X$.
	If $a\in cl(B)$, then $ea=a$ witnesses $\{a\}\,\delta_\pi\, B$ at $s_0=e$.
	Thus $top(\delta_\pi)\subseteq\tau$.

	By generalized Smirnov's theorem (see Theorem \ref{S:Smirnov}) the
	proximity $\delta_{\pi}$ corresponds to an $S$-compactification of
	$X$. In particular,
	$\delta_{\pi} \leq \beta_{\pi}$.
	Let $A, \ B$ be closed $\pi$-disjoint subsets in
	$X$. Then they are $\delta_{\pi}$-far. Then they are also
	$\beta_{\pi}$-far. There exists a $\beta_{\pi}$-uniform bounded
	function separating $A$ and $B$. Now observe that
	$\beta_{\pi}$-uniform function means exactly that it lies in
	$C_{\pi}(X)$ (see Remark \ref{rf:MaxScomp}).

	(3) $\Rightarrow$ (4). Take $f\in C_\pi(X)$ with $f|_A=0$ and $f|_B=1$.
	Put $O_A=\{f<1/3\}$ and $O_B=\{f>2/3\}$. The gaps between the corresponding
	levels of $f$ give $O_A\overline{\triangle}_\pi O_B$, $A\ll_\pi O_A$ and $B\ll_\pi O_B$
	by Lemma~\ref{l:funct-sep}.

	(4) $\Rightarrow$ (5): \ Define $B:=X \backslash O$. Then $A
	\overline{\triangle}_{\pi} B$. By (4) we can choose $\pi$-disjoint
	open nbds $O_A \in N_A(X)$ and $O_B \in N_B(X),$ such that $A
	\ll_{\pi} O_A$ and $B \ll_{\pi} O_B.$ Then $(X \backslash O_B)
	\overline{\triangle}_{\pi} B$. Since the open subsets $O_A$ and
	$O_B$ are disjoint we have $cl(O_A) \subset X \backslash O_B$.
	Therefore we get $cl(O_A) \overline{\triangle}_{\pi} B$. This
	means that $cl(O_A) \ll_{\pi} X \backslash B= O$.

	(5) $\Rightarrow$ (1). For closed $\pi$-disjoint $A,B$, apply (5) to $A\ll_\pi X\setminus B$.
	The open sets $O_1$ and $X\setminus cl(O_1)$ are disjoint, and $cl(O_1)\ll_\pi X\setminus B$
	gives $B\ll_\pi X\setminus cl(O_1)$.

	\sk

	Thus all five conditions are equivalent. We already
	established above that $\delta_{\pi}$ is a continuous proximity on
	the space $X$ and also $\delta_{\pi} \leq \beta_{\pi}$. By the
	characterization of $\beta_{\pi}$ if two subsets $A$ and $B$ are
	$\beta_{\pi}$-far then $A$ and $B$ are separated by a function
	from $C_{\pi}(X)$. Then $cl(A)$ and $cl(B)$ are separated by the
	same function. By Lemma \ref{l:funct-sep} we get that $cl(A)
	\bar{\triangle}_{\pi} cl(B)$. This means that $A
	\bar{\delta}_{\pi} B$. Thus $\delta_{\pi} \geq \beta_{\pi}$. So we
	get $\delta_{\pi} = \beta_{\pi}$, as desired.
\end{proof}
\begin{cor} Every compact Hausdorff space with a jointly continuous monoidal action is $S$-normal.
\end{cor}
\begin{proof}
	By Lemma~\ref{f-c=r}, $C_\pi(X)=C(X)$. Normality of the compact Hausdorff space $X$
	now gives condition (3) of Theorem~\ref{th:S_norm}.
\end{proof}

For a separately continuous action this corollary can fail. Let $X$ be the disjoint union
of two convergent sequences $a_n\to a$ and $b_n\to b$, including their limits.
Give $G=\bigoplus_{n\ge1} C_2$ the topology induced by $\prod_{n\ge1} C_2$, with $C_2$ discrete.
The $n$-th generator $g_n$ interchanges $a_n,b_n$ and fixes all other points.
Each group element acts by a homeomorphism and each point stabilizer is open, so the action
is separately continuous. The fixed points $a,b$ are $\pi$-disjoint. Since $g_n\to e$,
every $f\in C_\pi(X)$ satisfies $|f(a_n)-f(b_n)|\to0$, whence $f(a)=f(b)$.

\begin{remark} \label{r:norm-gr-case}\label{p:G-tyh-from-G-nor}
	Suppose that $X$ is Hausdorff and $S$-normal. Since $\delta_\pi=\beta_\pi$,
	$\delta_\pi$ is compatible with the topology of $X$ iff $X$ is $S$-Tychonoff,
	or equivalently iff each $\{a\}$ is $\pi$-disjoint from every closed $B$ with $a\notin B$.
	For a topological group $G$, continuity of the orbit map $g\mapsto ga$ gives
	$Ua\subseteq X\setminus B$ for some $U\in N_e(G)$, which is precisely
	the group criterion of Lemma~\ref{l:gr}(1). Thus every Hausdorff $G$-normal space is
	$G$-Tychonoff. Example~\ref{normal-not-tychonoff} gives a monoid action for which this conclusion fails.
\end{remark}

\subsection{Urysohn's Theorem for semigroup actions}

We characterize $\pi$-uniform functions by stable Urysohn systems. This characterization
also applies to separately continuous semigroup actions. For group actions see
\cite{Me-diss85,nAnton07}.

\begin{defin}\label{df:sm_uris}
	Let $\Sigma=\{\Gamma_r:r\in R\}$ be a family of open subsets of a topological
	space $X$, where $R$ is a dense subset of the closed unit interval $I:=[0,1]$. We say that
	$\Sigma$ is a \emph{Urysohn system} (\emph{u-system}, in short)
	if it satisfies the following condition:
	$$
	(r_1,r_2)\in R \times R, \ \ r_1<r_2 \
	\Rightarrow \ \cl(\G_{r_1}) \subseteq \G_{r_2}.
	$$
\end{defin}

\sk

The \emph{u-function} of $\Sg$ is the continuous function $f_\Sg\colon X\to[0,1]$ given by
\begin{gather}\label{fr:ur_fun}
f_\Sg(x):=\inf\{r\in R:x\in\G_r\},\qquad \inf\emptyset:=1.
\end{gather}
Conversely, for every continuous $f\colon X\to[0,1]$ and every dense $R\subseteq[0,1]$,
the family $\Sg_f=\{\G_r=f^{-1}([0,r)):r\in R\}$ is a u-system with $f_{\Sg_f}=f$.
In particular, a point where $f=1$ belongs to no level.

\begin{defin}\label{df:stb.syst}
	Let $\pi\colon S\times X\to X$ be a separately continuous semigroup action.
	A u-system $\Sg=\{\G_r:r\in R\}$ is \emph{stable} \wrt $\pi$ if
	$\G_r\ll_\pi\G_q$ whenever $r,q\in R$ and $r<q$. Equivalently, for each such pair
	and each $s_0\in S$ there exists $U\in N_{s_0}(S)$ with
	$U^{-1}\G_r\subseteq U\star\G_q$ (Lemma~\ref{l:propOF}(8)).
\end{defin}

\begin{thm} \label{th:chesnok}
	Let $\pi\colon S\times X\to X$ be a separately continuous semigroup action.
	Then the u-function $f_{\Sg}$ of a u-system $\Sigma=\{\Gamma_r: \ r\in R\}$
	is in $C_{\pi}(X)$ %
	if and only if $\Sg$ is stable.
\end{thm}
\begin{proof}
Write $f=f_\Sg$. Suppose first that $\Sg$ is stable.
Fix $s_0\in S$ and $0<\eps\le1$.
	By density of $R$, the compact set $K_\eps=\{(a,b)\in I^2:b-a\ge\eps\}$
	has a finite cover of the form
	\begin{equation}\label{fr:SQ_cond}
	K_\eps\subseteq\bigcup_{i=1}^m\{(a,b)\in I^2:a<r_i<q_i<b\},
	\qquad r_i,q_i\in R.
	\end{equation}
Intersecting the stability neighborhoods of $s_0$ for these finitely many pairs,
we obtain $U\in N_{s_0}(S)$ with $U^{-1}\G_{r_i}\subseteq U\star\G_{q_i}$
for every $i$.
	By nesting and the definition of the infimum,
	\begin{equation}\label{fr:SGm_cond1}
	\{f<r\}\subseteq\G_r\subseteq\{f\le r\}\qquad (r\in R).
	\end{equation}
	If $f(tx)-f(sx)\ge\eps$ for some $s,t\in U$ and $x\in X$, then
	\eqref{fr:SQ_cond} gives $f(sx)<r_i<q_i<f(tx)$ for some $i$.
Thus $sx\in\G_{r_i}$ and $tx\notin\G_{q_i}$, a contradiction.
Hence $|f(tx)-f(sx)|<\eps$ for all $s,t\in U$ and $x\in X$.
Taking $t=s_0$ gives $f\in C_\pi(X)$.

	Conversely, let $f\in C_\pi(X)$ and fix $r<q$ in $R$ and $s_0\in S$.
By $\pi$-uniformity at $s_0$ with tolerance $(q-r)/2$, we can choose
$U\in N_{s_0}(S)$ so that $|f(tx)-f(sx)|<q-r$ for all $s,t\in U$ and $x\in X$.
	If $sx\in\G_r$, then $f(sx)\le r$ and $f(tx)<q$, so $tx\in\G_q$
	by \eqref{fr:SGm_cond1}. Thus $U^{-1}\G_r\subseteq U\star\G_q$, as required.
\end{proof}

\sk

\subsection{Some examples}

\begin{example}
	Let $X$ be a locally compact Hausdorff space. The relation
	$$
	A \~dl_a B\ \Longleftrightarrow\
	cl(A)\cap cl(B)=\emptyset\ \text{ and at least one of }cl(A),cl(B)\text{ is compact}
	$$
	defines a compatible proximity. Its compactification is the one-point Alexandrov
	compactification if $X$ is noncompact, and $X$ itself if $X$ is compact.
\end{example}

For a jointly continuous action of a topological group $G$ on $X$ this is a $G$-proximity,
by de Vries' theorem on the one-point $G$-compactification
(\cite{Vr-can75}, Theorem~\ref{t:LocCom-G} below). For the failure in the semigroup case
see \cite[Example~3.1.10]{BJM}, \cite[Section~7, Example~1]{BH96}, or Example~\ref{normal-not-tychonoff} below.

\begin{example}
	Let $(X,d)$ be a metric space. Define a binary
	relation on subsets of $X$ as follows:
	$$
	A \dl _0 B \Leftrightarrow
	\begin{cases}
	A \dl_d B \sp \\
	\ \text{or}  \\
	\diam(A) =\infty \ \ \& \ \ \diam(B)=\infty
	\end{cases}
	$$
	where $\dl_d$ is the standard metric proximity:
	$A \dl_d B \Leftrightarrow d(A,B)=0$ (Example \ref{ex:metr_prox}).

	For every metric space $(X,d)$, $\dl_0$ is a separated proximity,
	$\dl_d \geqslant \dl_0$ and
	$top(\dl_0)=top(\dl_d)$.
	Indeed, for a nonempty far pair one member, say $A$, is bounded and $d(A,B)>0$.
	For $0<r<d(A,B)$ the $r$-neighborhood of $A$ is bounded, is far from $B$,
	and has complement far from $A$. This gives (P5), and nearness to a singleton
	is exactly metric nearness. In particular $\dl_0$ applies to Banach spaces.

\end{example}

\begin{example} \label{e:mtr_prx}

	Let $X=V$ be a Banach space. Then the group of all linear
	continuous automorphisms
	$
	GL(V) \subset L(V,V)
	$
	is a topological group \wrt the operator norm.
	The natural action
	$$
	\pi\colon GL(V) \x V \to V, \ \ \pi(L,v)=Lv
	$$
	is jointly continuous for the norm topology on $V$. Every $L\in GL(V)$ is bi-Lipschitz
	and preserves boundedness in both directions, so it preserves $\dl_0$.
	If $A,B$ are $\dl_0$-far and $A$ is the bounded member, then
	$\|(L-I)a\|\le\|L-I\|\,\|a\|$ gives $UA\cap B=\emptyset$ for some $U\in N_I(GL(V))$.
	By Lemmas~\ref{l:transl} and~\ref{l:gr}, $\dl_0$ is a $GL(V)$-proximity.
	In particular, $V$ is $GL(V)$-Tychonoff.
\end{example}

\begin{example} \label{e:ExEqunif}
	Let $V$ be a Banach space.
	Consider the action of the topological
	monoid $S:=(\Theta(V),\norm{\cdot})$ (with the operator norm
	topology) on the unit ball $(B_V,\norm{\cdot})$. Then \ben
	\item The norm uniformity
	$\mu_d$ on $B_V$ is an equiuniformity.
	\item The norm proximity $\dl_d$ on $B_V$ is an $S$-proximity.
	\item
	$(S,B_V)$ is $S$-Tychonoff.
	\een
	Indeed, each $T\in\Theta(V)$ is a contraction and
	$\sup_{v\in B_V}\|Tv-Lv\|\le\|T-L\|$ for $T,L\in\Theta(V)$.
\end{example}

\begin{example} \label{normal-not-tychonoff}
	(\texttt{$S$-normal which is not $S$-Tychonoff}). Consider the
	(linear) action of the compact multiplicative monoid
	$S:=([-1,1],\cdot)$ on $X:=\R$. Given $a,b\in\R$ and a nbd $U$ of $0$ in $S$,
	choose $z>0$ large enough that $a/z,b/z\in U$. Thus $z\in U^{-1}\{a\}\cap U^{-1}\{b\}$.
	Every $\pi$-disjoint pair has an empty member, so $X$ is $S$-normal.
	By Lemma~\ref{l:funct-sep} every $f\in C_\pi(X)$ is constant. Hence $\delta_\pi$
	is the proximity of the constant compactification $X\to\{*\}$, and $X$ is not $S$-Tychonoff.
	In the sense of Ball and Hagler, $\{1\}$ and $\{-1\}$ are disjoint:
	at $s_0=0$ both fixed preimages are empty, and near $s_0\ne0$ the sign is constant.
	Since $C_\pi(X)$ cannot separate this pair, their normality condition fails
	\cite[Theorem~46]{BH96}.
\end{example}

For a Hausdorff $G$-space, $G$-normality implies $G$-Tychonoffness (Remark~\ref{r:norm-gr-case}).

\begin{remark} \label{r:right}
	From Example \ref{ex:gr_prox} we know that the relation
	$\dl_R$
	defined by
	$$
	A \dl_R B \Leftrightarrow
	\forall U \in N_e(G): \ UA \cap B \neq  \emptyset
	$$
	is a compatible proximity on $G/H$ for every topological group $G$
	and its subgroup $H$. In fact it is a $G$-proximity for the left
	action $\pi \colon G \times G/H \to G/H$.
	The proximity $\dl_R$ is separated if and only if $H$ is closed
	in $G$.
\end{remark}

\sk
\subsection{Equinormal group actions}

\begin{lem} \label{l:gr}
	Let $\pi\colon G\times X\to X$ be a separately continuous action of a topological group $G$.
	\ben

	\item
	The relation $\triangle_{\pi}$ (Definition \ref{d:semcase}) can be described in a simpler way:
	\begin{gather}\label{fr:pr.tr}
	A \triangle_{\pi}B \ \text{if and only if} \ UA \cap B \!= \emptyset \text{ for every }  \ U \in N_e(G).
	\end{gather}
	Furthermore $\triangle_{\pi}$ is a proximity on the set $X$ and
	$top(\triangle_{\pi}) \supseteq top(X)$ holds.

	In particular we have

	\bit \item [(a)] $A$ and $B$ are
	\emph{$\pi$-disjoint} if and only if $UA \cap B = \emptyset$ for some $U \in
	N_e(G)$.
	\item [(b)]
	$A \ll_{\pi} D$
	if and only if $UA \subset D$ for some $U \in N_e(G)$. \eit
	\item
	The family of entourages $\{\eps_U\}_{U \in N_e(G)}$ where
	$$\eps_U:=\{(u_1x, u_2x) \in X
	\times X| \ x \in X, \ u_1, u_2 \in U\}$$ is a base of a
	uniformity $\U_{\pi}$ on the set $X$ such that the corresponding
	proximity $\delta_{\U_{\pi}}$ is exactly $\triangle_{\pi}$.
	\een
\end{lem}
\begin{proof}
	By Lemma~\ref{l:propOF}(7), $\eps_U=\{(y,gy):y\in X,\ g\in UU^{-1}\}$ and
	$\dl_{\U_\pi}=\triangle_\pi$. This gives \eqref{fr:pr.tr}, (a) and (b).
	Continuity of the orbit map at $e$ gives $Ux\subseteq O$ for every nbd $O$ of $x$
	and some $U\in N_e(G)$, whence $top(\triangle_\pi)\supseteq top(X)$.
\end{proof}

\begin{lem} \label{l:gr-funct}
	Let $\pi$ be as in Lemma~\ref{l:gr} and let $f\in C(X)$.
	The following are equivalent. \ben
	\item %
	$f\colon X \to \R$ is $\pi$-uniform.
	\item
	For every $\eps >0$ there exists a nbd $U \in N_e(G)$ such that
	$$
	|f(ux) - f(x) | <\eps \quad \forall \ (u,x) \in U \times X.
	$$
	\item
	$f\colon X \to \R$ is $\U_{\pi}$-uniformly continuous.
	\item
	$f\colon X \to \R$ is $\delta_{\U_{\pi}}$-uniform mapping. \een
\end{lem}
\begin{proof}
	For (1)--(3) use $s=(ss_0^{-1})s_0$ and the entourages of Lemma~\ref{l:gr}(2).
	For (3) $\Rightarrow$ (4), a uniformly continuous map preserves nearness for the induced
	proximities. Conversely the range of $f$ lies in a compact interval. By Fact~\ref{th:prox_etnd}(1),
	a proximity map into this interval is uniformly continuous for the totally bounded uniformity
	inducing $\triangle_\pi$, hence also for the finer uniformity $\U_\pi$.
\end{proof}

\begin{defin} \label{d:a-f}
	Let $\pi$ be as in Lemma~\ref{l:gr} and let $A$ be a subspace of $X$,
	not necessarily $G$-invariant. \ben
	\item
	The subspace proximity on $A \subset X$ induced by $\triangle_{\pi}$ is denoted by
	$\triangle_{\pi}^A.$

	\item
	Let $f\colon A \to \R$ be a bounded continuous function on $A$. We say
	that $f$ is \emph{$\pi$-uniform} if it is a proximal mapping on
	the subspace $(A,\triangle_\pi^A)$. Equivalently, for every $\eps>0$ some $U\in N_e(G)$ satisfies
	$$
	|f(ua)-f(a)|<\eps \qquad (u\in U,\ a\in A,\ ua\in A).
	$$\een
\end{defin}

\begin{remark} \label{r:soglas}
	If $A$ is a $G$-invariant subspace of $X$ then Definitions
	\ref{d:a-f}.2 and \ref{d:ruc} agree.
\end{remark}

\begin{thm} \label{Thm-gr} Let $X$ be a Tychonoff space with a separately continuous action of a topological group $G$.
	The following are equivalent: \ben
	\item
	$X$ is $G$-normal (that is for every pair of $\pi$-disjoint closed
	subsets $A$ and $B$ there exist disjoint open nbds $O_1$ and $O_2$
	such that $A \ll_{\pi} O_1$ and $B \ll_{\pi} O_2$).
	\item
	For every pair of $\pi$-disjoint closed subsets $A$ and $B$ there
	exist $\pi$-disjoint open nbds $O_1$ and $O_2$ such that $A
	\ll_{\pi} O_1$ and $B \ll_{\pi} O_2$.

	\item
	For every pair of $\pi$-disjoint closed subsets $A$ and $B$ there
	exist $\pi$-disjoint nbds
	$O_1$ and $O_2$.

	\item
	The relation
	$$
	A \delta_{\pi} B  \Leftrightarrow U cl(A) \cap cl(B) \neq
	\emptyset \quad \ \forall \  U \in N_e(G)
	$$
	is a proximity on $X$.
	\item $C_{\pi}(X)$ separates closed $\pi$-disjoint subsets
	in $X$.
	\item Every $\pi$-uniform function $f\colon A \to \R$ (in the sense of
	Definition
	\ref{d:a-f}.2) on a closed subset $A \subset X$ is a
	restriction of a $\pi$-uniform function $F\colon X \to \R$.

	\een
	Furthermore, under these equivalent conditions $\delta_\pi$ is a compatible
	$G$-proximity on $X$ and $\delta_\pi=\beta_\pi$.
\end{thm}
\begin{proof}
	(1) $\Leftrightarrow$ (2) $\Leftrightarrow$ (4) $\Leftrightarrow$ (5).
	In (4), each $g\in G$ preserves $\delta_\pi$ since it preserves closures and
	$U\mapsto gUg^{-1}$ preserves $N_e(G)$. Also every $\delta_\pi$-far pair is
	$\pi$-disjoint. Thus, once $\delta_\pi$ is a proximity, it is a $G$-proximity by
	Lemma~\ref{l:transl}. The equivalences now follow from Theorem~\ref{th:S_norm}
	and Lemma~\ref{l:gr}.

	(2) $\Rightarrow$ (3): Is trivial.

	(3) $\Rightarrow$ (1): There exists $U(e)$ such that $UO_1 \cap
	UO_2 =\emptyset$, where $O_1$ and $O_2$ are nbd's of $A$ and $B$
	respectively. We can suppose that $O_1$ and $O_2$ are open
	(passing to the interiors if necessary).
	Take a symmetric nbd
	$V(e)$ s.t. $VV \subset U$. Define $O_1':=VO_1$ and $O_2':=VO_2$.
	Then still $O_1'$ and $O_2'$ are $\pi$-disjoint (because $VO_1'
	\cap VO_2' =\emptyset$) and also $A \ll_{\pi} O_1'$ and $B
	\ll_{\pi} O_2'$ by Lemma \ref{l:gr} (because, $VA \subset
	VO_1=O_1'$ and $VB \subset VO_2=O_2'$).

	(4) $\Rightarrow$ (6). Let $A$ be closed and $f\colon A\to[a,b]$ be $\pi$-uniform
	in the sense of Definition~\ref{d:a-f}(2). If $C,D\subseteq A$ have images at positive
	distance, their closures in $X$ lie in $A$ and still have images at positive distance,
	by continuity of $f$. Since $f$ is proximal for $\triangle_\pi^A$, these closures
	are $\pi$-disjoint. Thus $C$ and $D$ are $\delta_\pi$-far. This proves that $f$ is
	proximal for $\delta_\pi|_A$. Fact~\ref{th:prox_etnd}(3) extends $f$ to a proximity map
	$F\colon (X,\delta_\pi)\to[a,b]$. Since $\delta_\pi=\beta_\pi$ by Theorem~\ref{th:S_norm},
	$F\in C_\pi(X)$.

	(6) $\Rightarrow$ (5). Let $A$ and $B$ be $\pi$-disjoint closed
	subsets of $X$. Define the function $f\colon A \cup B \to [0,1]$ by
	$f(x)=0$ for every $x \in A$ and $f(x)=1$ for every $x \in B$. It
	is easy to see that $f$ is a $\pi$-uniform function on $A \cup B$
	in the sense of Definition \ref{d:a-f}.2. By assumption (6), $f$
	is a restriction of a $\pi$-uniform function $F\colon X \to \R$. The
	latter function clearly separates $A$ and $B$. This proves (5).

	Finally, compatibility of $\delta_\pi$ follows from the fact
	that every singleton $\{a\}$ and a closed subset $B$ with $a
	\notin B$ are $\pi$-disjoint by continuity of the orbit map at $e$ (Remark
	\ref{r:norm-gr-case}).
\end{proof}

For a related measure-theoretic construction see the proof of \cite[Theorem~3.9]{GW05}.
For a quantitative equivariant Urysohn lemma see \cite{nAnton07}.

\begin{lem} \label{lem2}
	\cite{Me-diss85}
	Suppose that a $G$-space $X$, as a topological space, is normal.
	The following are equivalent: \ben
	\item
	For every pair of $\pi$-disjoint closed subsets $A$ and $B$ in the
	$G$-space $X$ there exists $U \in N_e(G)$ such that $cl(UA) \cap
	cl(UB) =\emptyset$.
	\item
	$X$, as a $G$-space, is $G$-normal. \een
\end{lem}
\begin{proof} (1) $\Rightarrow$ (2): \
	By the normality there exist disjoint nbds $O_1$ and $O_2$ of the
	closed disjoint subsets $cl(UA)$ and $cl(UB)$. Then $A \ll_{\pi}
	O_1$ and $B \ll_{\pi} O_2$.

	(2) $\Rightarrow$ (1). Apply Theorem~\ref{th:S_norm}(3) and Lemma~\ref{l:pi-disjNecess}.
\end{proof}

By a theorem of de Vries \cite{Vr-loccom78}, every Tychonoff space with a jointly continuous action
of a locally compact Hausdorff group $G$ is $G$-Tychonoff. If $X$ is normal, more holds.

\begin{thm} \label{t:lc-norm}
	\cite{Me-EqNorm83}
	Let $G$ be a locally compact Hausdorff group acting jointly continuously on a normal
	Hausdorff space $X$. Then \ben
	\item $X$ is $G$-normal.
	\item \label{t:Sm} For every closed $G$-subspace $A$ in $X$
	the compactifications $A \to \beta_G A$ and $A \to cl(A) \subset
	\beta_G X$ are equivalent.
	\een
\end{thm}
\begin{proof} (1):
	Let $A,B$ be closed and $\pi$-disjoint. Choose $U\in N_e(G)$ with
	$UA\cap UB=\emptyset$, and a compact identity nbd $K\subseteq U$.
	For each closed $C\subseteq X$, the set $KC$ is the projection onto $X$ of
	$\{(k,x)\in K\times X:k^{-1}x\in C\}$. This set is closed by joint continuity,
	and the projection is closed by compactness of $K$. Thus $KA,KB$ are disjoint
	closed sets, and Lemma~\ref{lem2} applies.

	(2): By (1) and Theorem \ref{Thm-gr}.6 every $\pi$-uniform
	function on $A$ can be extended to a $\pi$-uniform function on
	$X$. This implies that the $G$-compactifications $A \to \beta_G A$
	and $A \to cl(A) \subset \beta_G X$ are equivalent (both
	correspond to the same algebra $C_{\pi}(A)$).
\end{proof}

\begin{cor} \label{c:ForGnormal}
	Let $X$ be a Hausdorff $G$-normal space. By Theorem~\ref{Thm-gr}(4) the relation
	$$
	A \delta_{\pi} B  \Leftrightarrow U cl(A) \cap cl(B) \neq
	\emptyset \quad \ \forall \  U \in N_e(G)
	$$
	is a proximity on $X$ inherited from the maximal $G$-compactification $X \to \beta_GX$.
\end{cor}

\begin{prop} \label{p:coset}
	\cite{Me-EqNorm83}
	For every Hausdorff topological group $G$ and
	every closed subgroup $H$ the corresponding coset $G$-space $G/H$
	is $G$-normal.
\end{prop}
\begin{proof}
	The uniformity $\U_\pi$ is the right uniformity of $G/H$ and induces the quotient
	topology. Its proximity $\dl_R$ is therefore unchanged on passing to closures.
	By Remark~\ref{r:right} and Lemma~\ref{l:gr}, $\delta_\pi=\triangle_\pi=\dl_R$.
	Now apply Theorem~\ref{Thm-gr}(4).
\end{proof}

Proposition~\ref{p:coset} and Remark~\ref{r:norm-gr-case} give again
de Vries' result \cite{Vr-can75} that every Hausdorff coset space $G/H$ is $G$-Tychonoff.
There exists a $G$-normal $G$-space $X$ which is not normal as a
topological space. Indeed take a
topological group $G$ which is not normal and consider the
$G$-space $G$ under the left action.

\begin{cor}
	The following actions, being coset spaces, are equinormal:
	\begin{enumerate}
		\item $(U(H),\s_H)$, with the strong operator topology on the unitary group and the norm topology
		on the unit sphere of a nonzero Hilbert space $H$.
		\item $(\Is(\mathbb{U}),\mathbb{U})$, with the pointwise topology on the isometry group of the
		Urysohn space $\mathbb{U}$.\footnote{For the Urysohn space see, for example, \cite{Pe-nbook}.}
		\item $(GL(V),V\setminus\{0\})$ for a nonzero normed space $V$, with the operator norm on
		$GL(V)$ and the norm topology on $V\setminus\{0\}$.
		\item $(GL(V),P_V)$ for such a space $V$, with the quotient topology on its projective space $P_V$.
	\end{enumerate}
\end{cor}

It follows in particular by (4) that $P_V$ is $GL(V)$-Tychonoff.
This fact %
is  easy to prove using
equiuniformities (cf. \cite{Pe-nbook}).

For $0\ne z\in V$ the orbit map $g\mapsto gz$ from $GL(V)$ onto $V\setminus\{0\}$
is open by \cite[Proposition~2.3]{Me-Gmin98} for real normed spaces. The same proof works
over the complex field: the rank-one operator $I+f(\cdot)y$ is invertible whenever $1+f(y)\ne0$.
Composing the orbit map with the open quotient $V\setminus\{0\}\to P_V$ gives the open
orbit map at the line spanned by $z$.

The next proposition answers both parts of \cite[Question~3.5]{Me-opit07}
(see also \cite[Question~8.11]{GM-prox10}).
\begin{prop} \label{q:Gnorm} \AIproofmark[OpenAI Codex]
	The action of $U(\ell_2)$ on $\ell_2$ and the action of $\Is(\ell_p)$ on $\s_{\ell_p}$
	for $1<p<\infty$, $p\ne2$, are $G$-Tychonoff and fail to be $G$-normal.
	Here both groups carry the strong operator topology, both spaces carry the norm topology,
	and $\Is(\ell_p)$ consists of the surjective linear isometries.
\end{prop}
\begin{proof}
	Both actions are jointly continuous and preserve the norm metric, so they are
	$G$-Tychonoff by Theorem~\ref{l:U}. In each case take $A=\{e_n:n\ge2\}$ for the
	standard unit vectors and put $B=\{b_n:n\ge2\}$. In $\ell_2$ let $b_n=(1+1/n)e_n$.
	Then $GA\cap B=\emptyset$ since every vector in $GA$ has norm one.
	On $\s_{\ell_p}$ let $b_n=(e_n+n^{-1}e_1)/(1+n^{-p})^{1/p}$.
	By Lamperti's theorem for counting measure \cite[Theorem~3.1]{Lamperti58},
	every surjective linear isometry of $\ell_p$ permutes the unit vectors up to
	scalars of modulus one. Thus $GA\cap B=\emptyset$ here as well, since each $b_n$
	has two-point support. In both cases $A,B$ are $\pi$-disjoint. They are closed
	since the $e_n$ are uniformly separated and $\|b_n-e_n\|\to0$.

	Fix $U\in N_e(G)$. Choose $v_1,\ldots,v_m$ and $\eps>0$ so that
	$\{T\in G:\|Tv_j-v_j\|<\eps,\ 1\le j\le m\}\subseteq U$.
	Writing $v_j^{(N)}$ for the truncation to the first $N$ coordinates, choose $N$ with
	$2\|v_j-v_j^{(N)}\|<\eps$ for every $j$. Every coordinate permutation $P$
	fixing the first $N$ coordinates belongs to $U$, since
	$\|Pv_j-v_j\|\le 2\|v_j-v_j^{(N)}\|$.
	Fix $k>\max\{N,1\}$. For $n>k$ the transposition $P_{kn}$ lies in $U$ and
	$\|P_{kn}b_n-e_k\|=\|b_n-e_n\|\to0$. Hence $e_k\in A\cap cl(UB)$.
	As $U$ was arbitrary, Lemma~\ref{lem2} rules out $G$-normality in both cases.
\end{proof}

The following translation action gives another example with a compatible $G$-invariant metric.

\begin{example} \cite[page 60]{Me-diss85}
	The action of the group $\Q$ of rational numbers on $\R$ by
	translations is $G$-Tychonoff but not $G$-normal.
\end{example}
\begin{proof}
	The usual metric is invariant, so Theorem~\ref{l:U} gives $G$-Tychonoffness.
	Let $A$ be the set of primes and $B=\{p+1/\sqrt p:p\in A\}$. Both sets are closed in
	$\R$ and their $\Q$-orbits are disjoint, since $A\subseteq\Q$ and $B\cap\Q=\emptyset$.
	For every $V\in N_0(\Q)$ choose $\eta>0$ with $(-\eta,\eta)\cap\Q\subseteq V$.
	For any prime $p$ with $1/\sqrt p<\eta$ we have $p+1/\sqrt p\in cl(V+p)\cap B$.
	Now apply Lemma~\ref{lem2}.
\end{proof}

The idea of this example leads to a generalized version.

\begin{exer} \label{ex:dense-proper-translations}
	Let $X$ be a metrizable nonprecompact group. Suppose that $G$ is a
	dense proper subgroup of $X$. Then the natural $G$-space $X$
	(under left translations) is not $G$-normal.
\end{exer}

\begin{prop} \label{notRaikovnot} \cite[Proposition 2.5]{MeSc98}
	Let $G$ be a Hausdorff topological group which is not Raikov
	complete. Then there exists a normal Hausdorff $G$-space $X$ of weight
	$w(X)=w(G)$ which is not $G$-normal.
\end{prop}
\begin{proof}
	Let $\hat G$ be the Raikov completion of $G$. By Brook's theorem
	(Corollary~\ref{c:Brook}), $\hat G$ is $\hat G$-Tychonoff under left translation.
	By Theorem~\ref{t:G-Sklyarenko}(2) choose a proper $\hat G$-compactification
	$\hat G\hookrightarrow Y$ with
	$w(Y)\le w(\hat G)\cdot l^u(\hat G)\le w(\hat G)=w(G)$.
	The embedding gives $w(Y)=w(G)$. Take a local base $\g$ at $e$ in $G$ with
	$|\g|=\chi(G)$. The topological sum $X=\bigoplus_{U\in\g}(Y\times\{U\})$,
	with the action restricted to $G$ in each summand, is normal and has weight $w(G)$.

	For each $U\in\g$, $cl_{\hat G}(U)$ contains a nbd of $e$ in $\hat G$.
	Since $G$ is a proper dense subgroup, choose $g_U\in cl_{\hat G}(U)\setminus G$. Put
	$$
	A=\{(g_U,U):U\in\g\},\qquad B=\{(e,U):U\in\g\}.
	$$
	Each set has one point in each summand, so both are closed. Their $G$-orbits are
	disjoint since $g_U\notin G$. Yet $(g_V,V)\in cl_X(VB)\cap A$ for every $V\in\g$.
	By Lemma~\ref{l:pi-disjNecess}, no function in $C_\pi(X)$ separates $A$ and $B$.
	Theorem~\ref{th:S_norm}(3) now gives the conclusion.
\end{proof}

\begin{remark} \label{r:LCgrBelow}
	By Theorem~\ref{t:LCgrG-norm} below (see \cite[Theorem~5.2]{MeSc98}), a Hausdorff topological group $G$ is locally compact
	iff every jointly continuous action of $G$ on a normal Hausdorff space is $G$-normal.
\end{remark}

\newpage
\section*{Notes to Chapter~\thechapter}

It is instructive to compare the two natural uniformities on the unit sphere
$\s_H$ of an infinite-dimensional real Hilbert space $H$. The norm and the
weak topologies coincide on $\s_H$. However, the corresponding uniformities
behave quite differently with respect to the action of the group $G=\Is(H)$
endowed with the strong operator topology.

Indeed, let $(e_n)$ be an orthonormal sequence in $H$ and let $g_n$ be the
reflection in the hyperplane $e_n^\perp$. Then $g_n\to e$ in $G$, while
$\|g_ne_n-e_n\|=2$. Thus the norm uniformity, though $G$-invariant, is
not an equiuniformity. On the other hand, the weak uniformity is an
equiuniformity, as follows easily from the equality
\[
\sup_{x\in\s_H}|\lan gx-x,v\ran|=\|g^{-1}v-v\|,\qquad v\in H.
\]
Its completion is the weakly compact unit ball $B_H$. Moreover, the
corresponding $G$-compactification is generated by a single linear
functional (Exercise~\ref{ex:cyclic-Hilbert-sphere}). A remarkable result
of Stoyanov~\cite{DPS,Sto} asserts that, for separable $H$, this is the
greatest $G$-compactification of $\s_H$ (see Example~\ref{ex:St}).
This answers a question of Smirnov~\cite{Sm-geom} about the realization
of simple geometric objects as maximal equivariant compactifications.

For group actions, boundedness of a uniformity appears in Brook~\cite{Br}
under the name \emph{motion equicontinuity}. See also
\cite{Vr-Embed77,Vr-loccom78,Vr-can75,Ca} and the notion of
\emph{uniform action} in~\cite{Akin}. The term \emph{equiuniform} was
introduced in~\cite{Me-EqComp84}.

An interesting aspect of the passage from groups to semigroups concerns
the extension of multiplication to compactifications. Let $\xi$ be a
compatible right invariant uniformity on a Hausdorff topological semigroup
$S$ such that all left translations are uniformly continuous.
Kocak and Strauss~\cite[Theorems~14 and~17]{KS} showed that the Samuel
compactification $uS=u(S,\xi)$ is a right topological semigroup
compactification and that the action $S\times uS\to uS$ is jointly
continuous. Ferri and Strauss~\cite{FS} obtained a stronger result.
The multiplication on $uS$ is jointly continuous at every point of
$\widehat S\times uS$ (Corollary~\ref{c:str}). Here the first variable
may approach a point of $\widehat S$ through arbitrary points of $uS$.

The equivariant version of Smirnov's theorem on proximities for group
actions was obtained in an equivalent form by Smirnov in his joint
paper with Antonyan~\cite[Theorem~C4]{AS}.
For semigroup actions see~\cite[Theorem~5.6]{GM-prox10}, where joint
continuity of the original action is assumed. In Theorem~\ref{S:Smirnov}
separate continuity suffices.

The notion of $G$-normality was introduced in~\cite{Me-EqNorm83,Me-diss85}.
One of the motivations was the following question of Yu.M.~Smirnov
(private communication). Given a closed $G$-subspace $A$ of a normal
Hausdorff $G$-space $X$, when can one identify $\beta_G A$ with the
closure of $A$ in $\beta_G X$? For locally compact Hausdorff groups
and jointly continuous actions the answer is affirmative
\cite{Me-EqNorm83} (Theorem~\ref{t:lc-norm}(2)).

\chapter{Classes of group actions}
\label{s:fun} \sk

This chapter concerns the compactifiability of group actions. Unless otherwise stated,
the groups are Hausdorff and their actions are jointly continuous.
A topological group $G$ is called a \textit{V-group}\index[t]{V-group} (in honor of Jan de Vries)
if every Tychonoff $G$-space is $G$-Tychonoff. J.~de Vries proved
that every locally compact group is a V-group~\cite{Vr-loccom78}
and asked whether every topological group has this property
\cite{Vr-can75}.
This problem was solved in~\cite{Me-Ex88}. The metric fan gives a negative answer even when
both $G$ and the phase space are Polish (Theorem~\ref{t:notGTych}
and Remark~\ref{r:NoG-compactif}(1)).

The authors of \cite{AS} withdrew their earlier claim of a
counterexample for $G=(\Q,+)$ (see \cite[p.~2]{Pest-Smirnov}).
For this particular acting group Smirnov's question is recorded in \cite{AAS}
and in \cite[Question~6.2]{Me-MaxEqComp}.

\begin{question} \label{q:SmirnovQ}\openquestionindex{q:SmirnovQ}{compactifiability of Tychonoff $\Q$-spaces (Smirnov)} (Yu.M. Smirnov, 1981)
	Let $(\Q,+)$ carry its usual topology. Does every Tychonoff $\Q$-space admit a
	proper $\Q$-compactification?
\end{question}

Theorem~\ref{t:LocPrecompMetr} gives an affirmative answer when the phase space is metrizable.

By Corollary~\ref{t:PolishV} below, a Polish group is a V-group iff it is locally compact.

Among the sufficient conditions for $G$-compactifiability discussed below are those for
actions by conjugation and, more generally, by group automorphisms. These actions lead to
the notion of a \textit{free topological $G$-group} introduced in \cite{Me-FreeTGr96}
(see Chapter~\ref{ch: FreeTopG-sp}).
The automorphizability of actions (Definition \ref{d:classes})  %
is closely related to the question when the given continuous homomorphism $f\colon G_1 \to G_2$ between topological groups is an epimorphism in the category of Hausdorff topological groups. See Section \ref{s:ep}.

\sk

\begin{defin} \label{d:classes}
	A $G$-space $X$ is called:
	\begin{enumerate}
		\item {\it $G$-automorphic}\index[t]{$G$-automorphic}, if $X$ is a topological group and each $g$-translation $X \to X$ is a group automorphism. We also say that $X$ is a
		{\it $G$-group}\index[t]{$G$-group}.
		\item \textit{$G$-automorphizable}\index[t]{$G$-automorphizable} if it embeds equivariantly into a $G$-group.
		\item \textit{$G$-linearizable} if it embeds equivariantly into a Hausdorff locally convex space with a jointly continuous linear $G$-action.
		\item \textit{Dynamically $G$-homogeneous}\index[t]{Dynamically $G$-homogeneous} if it is $G$-isomorphic to $G/H$ for some closed subgroup $H$ of $G$.
		\item \textit{$G$-homogenizable} if $G$ is a topological subgroup of some $G'$ and $X$ embeds $G$-equivariantly into $G'/H$ for some closed subgroup $H$ of $G'$, with the action restricted to $G$.
		\item Notation for some classes of $G$-spaces:

		$[Tych]^G$\index[s]{$[Tych]^G$} -- Tychonoff $G$-spaces;

		$Tych^G$\index[s]{$Tych^G$ compactifiable $G$-spaces} -- $G$-Tychonoff $G$-spaces;

		$HTych^G$\index[s]{$HTych^G$ homogenizable $G$-spaces} -- Dynamically homogenizable $G$-spaces;

		$ATych^G$\index[s]{$ATych^G$ Automorphizable $G$-spaces} -- Automorphizable $G$-spaces;

		$LTych^G$\index[s]{$LTych^G$ Linearizable $G$-spaces on l.c.s.} -- Linearizable $G$-spaces.
	\end{enumerate}
\end{defin}

\begin{prop} \label{p:incl-classes}\label{c:AintoH}
For every topological group $G$ we have the inclusions:
$$LTych^G \subseteq ATych^G \subseteq HTych^G \subseteq Tych^G \subseteq [Tych]^G. $$
\end{prop}
\begin{proof}
	A locally convex $G$-space is a $G$-group under addition. By Proposition~\ref{p:A-H},
	a $G$-group $L$ embeds equivariantly into the coset space $(L\rtimes G)/G$.
	Finally, Theorem~\ref{t:G/H} gives a proper $G'$-compactification of $G'/H$.
	The closure of the embedded $X$ in this compact space is a proper $G$-compactification of $X$.

\end{proof}

If $G$ is locally compact then every Tychonoff $G$-space is linearizable by Theorem~\ref{t:unLin} (see de Vries \cite{Vr-book75,Vr-Stek84} and Smirnov \cite{Smirnov76})
and hence all these classes coincide.
In general, $ATych^G \neq HTych^G$ and $LTych^G \neq ATych^G$ (Remark \ref{r:HnotA} and Example \ref{ex:AnotL}).

\sk
\section{Counterexamples to the G-compactification problem of J. de Vries}
\label{s:CountExVr}

We give the metric fan counterexample to de Vries' $G$-compactification problem \cite{Vr-can75}.

For a sequence of topological transformation groups $(G_n,X_n,\pi_n)$, let
$G=\prod_n G_n$ have the product topology and let $X=\bigsqcup_n X_n$ be the topological sum.
Write $j_n\colon G\to G_n$ for the projections and $i_n\colon X_n\hookrightarrow X$ for the inclusions.
The \textit{special equivariant sum} is the action given by
$g\,i_n(x)=i_n(j_n(g)x)$ for $x\in X_n$. It is continuous on each open set $G\times i_n(X_n)$.

\begin{thm} \label{t:notGTych}\label{q:V}
	A Polish group $G$ acts on the metric fan $Y=J(\aleph_0)$ so that the canonical map
	$Y\to\beta_G Y$ is injective but fails to be a topological embedding.
	For the action of the same group on the doubled fan $D$, the map $D\to\beta_G D$
	identifies the two base points.
\end{thm}
\begin{proof}
	For the single fan we use the construction of \cite[Proposition~1]{Me-Ex88}.
	Let $I=[0,1]$, $S=\{1/k:k\in\N\}$, and let $G_1$ be the pointwise stabilizer of $S$
	in $\Homeo(I)$ with the compact-open topology. The group $G_1$ fixes $0$ and
	each point of $S$, and acts transitively on each interval $(1/(k+1),1/k)$.
	Take the special equivariant sum of countably many copies $(G_n,I_n)$ of $(G_1,I)$
	and identify their zero points to a single point $w$. Give the resulting set $Y$
	the metric fan topology \cite{Eng}.\footnote{The figures in this section were drawn and provided by V. Pestov.} On each spine $I_n$ use the usual topology away
	from $w$, and at $w$ take as a base the sets of points of height less than $1/k$, $k\in\N$.
	These sets are $G$-invariant, giving joint continuity at $(g,w)$ for every $g\in G$.
	Elsewhere joint continuity follows from the action on the individual spine.
	Write $t_n$ for the tip of $I_n$.

	For every $f\in\RUC_G(Y)$ we claim that $\sup_{y\in I_n}|f(y)-f(w)|\to0$.
	Given $\eps>0$, choose $k$ so that $|f(y)-f(w)|<\eps/2$ at heights at most $1/k$
	on every spine. Choose an identity neighborhood $V$ such that
	$|f(gy)-f(y)|<\eps/(2k)$ for all $g\in V$ and $y\in Y$.
	By the product topology $j_n(V)=G_n$ for all sufficiently large $n$.
	On each such spine transitivity bounds the oscillation of $f$ on every open
	interval between consecutive marked points by $\eps/(2k)$. By continuity the
	same bound holds on its closure. The $k-1$ intervals from $1/k$ to $1$ now give the claim.
	\begin{figure}[ht]
		\begin{center}
			\scalebox{0.2}{\includegraphics{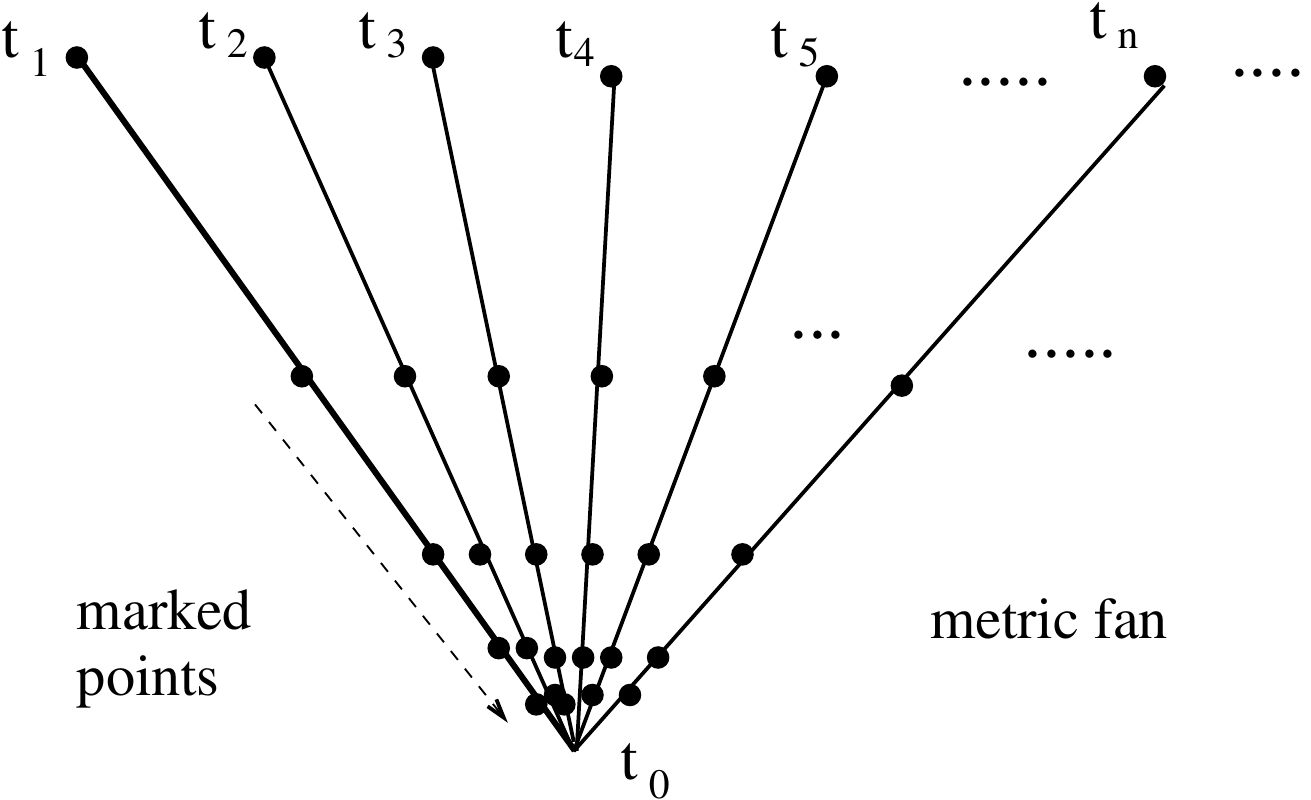}}
		\end{center}
	\end{figure}

	Thus the images of $t_n$ converge to the image of $w$ in every $G$-compactification,
	since the pullback of each continuous real function on a compact $G$-space belongs
	to $\RUC_G(Y)$. As $t_n$ does not converge to $w$ in $Y$, no such map is an embedding.
	On the other hand, the retraction onto $I_m$ which sends every other spine to $w$ is a
	continuous $G$-map into a compact $G$-space. These retractions separate points,
	so $Y\to\beta_G Y$ is injective.

	For the doubled fan $D$, glue two copies of $Y$ at their corresponding tips
	\cite[Section~3.2]{Pest-Smirnov}. The actions agree at the fixed tips and are jointly
	continuous on the two closed copies, hence on $D$. In any $G$-compactification of $D$,
	the images of the common tips converge to the image of each base point, by the
	single-fan argument on each copy. The two images coincide by Hausdorffness.
\end{proof}
\begin{figure}[ht]
	\begin{center}
		\scalebox{0.2}{\includegraphics{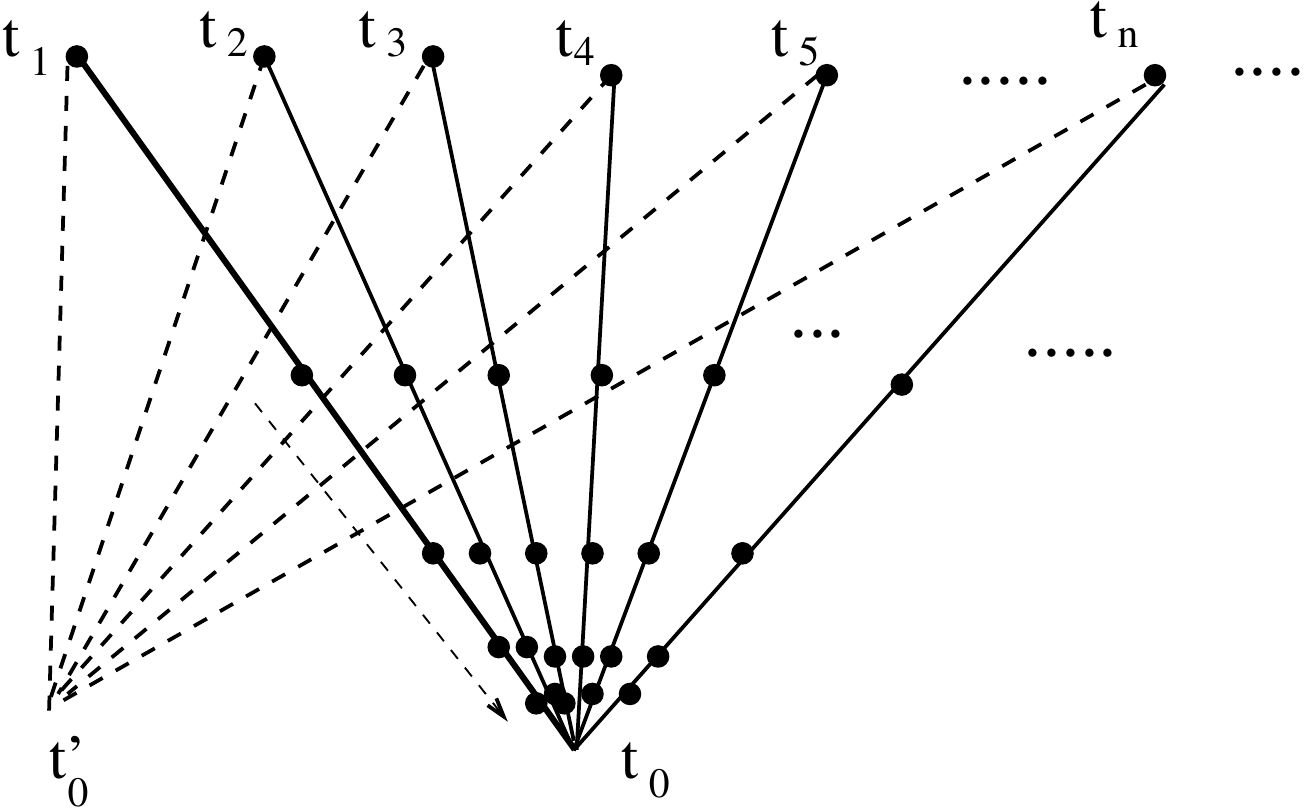}}
	\end{center}
\end{figure}

\begin{remark} \label{r:NoG-compactif} \
\begin{enumerate}
	\item The group $G$ and both spaces $Y,D$ in Theorem~\ref{t:notGTych} are Polish.
	Indeed, $G_1$ is closed in the Polish group $\Homeo(I)$ and $G=\prod_n G_n$.
	The graph metrics on $Y$ and $D$, with each spine of length one, are complete and separable.
	\item Since $G$ is Polish, every separately continuous action of $G$ on a compact Hausdorff
	space is jointly continuous (Remark~\ref{r:comp}). Hence neither $Y$ nor $D$ admits
	a proper semitopological $G$-compactification.
	\item The greatest $G$-compactification of the single fan has an explicit description.
	Identify $Y$ with $\bigcup_{n\in\N}[0,e_n]\subset\ell_2$ in the norm topology, where
	$(e_n)$ is the standard basis and $w=0$. Then $Y\to\beta_G Y$ is the identity
	map from $Y$ with the norm topology onto the same set with its weak topology.

	Indeed, on this bounded set the weak topology is the topology of coordinatewise
	convergence. Its image in $[0,1]^{\N}$ is defined by the closed conditions
	$x_i x_j=0$ for $i\ne j$. With this topology $Y$ is compact and the coordinatewise
	$G$-action is jointly continuous. It remains to check that every $f\in\RUC_G(Y)$
	is weakly continuous. Away from $0$ both topologies induce the usual interval
	topology locally. At $0$ the estimate in the proof of Theorem~\ref{t:notGTych}
	gives $|f-f(0)|<\eps$ on all but finitely many spines. On the remaining spines
	ordinary continuity at $0$ gives the required weak neighborhood by restricting
	those finitely many coordinates. The assertion follows from Corollary~\ref{Gelf}.
	For a related fan with a different acting group see \cite[Section~7, Example~2]{BH96}.
\end{enumerate}
\end{remark}

\begin{exer} \label{ex:doubled-fan} \emph{(The doubled fan)}
	Identify the two base points of the doubled fan $D$ in
	Theorem~\ref{t:notGTych}. Give the resulting bouquet of circles
	the usual topology on each circle. A neighborhood of the common point
	must contain all but finitely many whole circles and a relative
	neighborhood on each of the remaining circles.
	Show that the natural map represents $\beta_G D$ and that this
	compact space is homeomorphic to the Hawaiian earring.
\end{exer}

\begin{remark} \label{r:PestSmirnov} [\textbf{Pestov's solution of Smirnov's problem}]
	In the 1980s Yu.M. Smirnov asked whether a nontrivial Tychonoff $G$-space can have
	only the singleton as a $G$-compactification \cite{Me-opit07,MeSc98}.
	\begin{figure}[ht]
		\begin{center}
			\scalebox{0.3}{\includegraphics{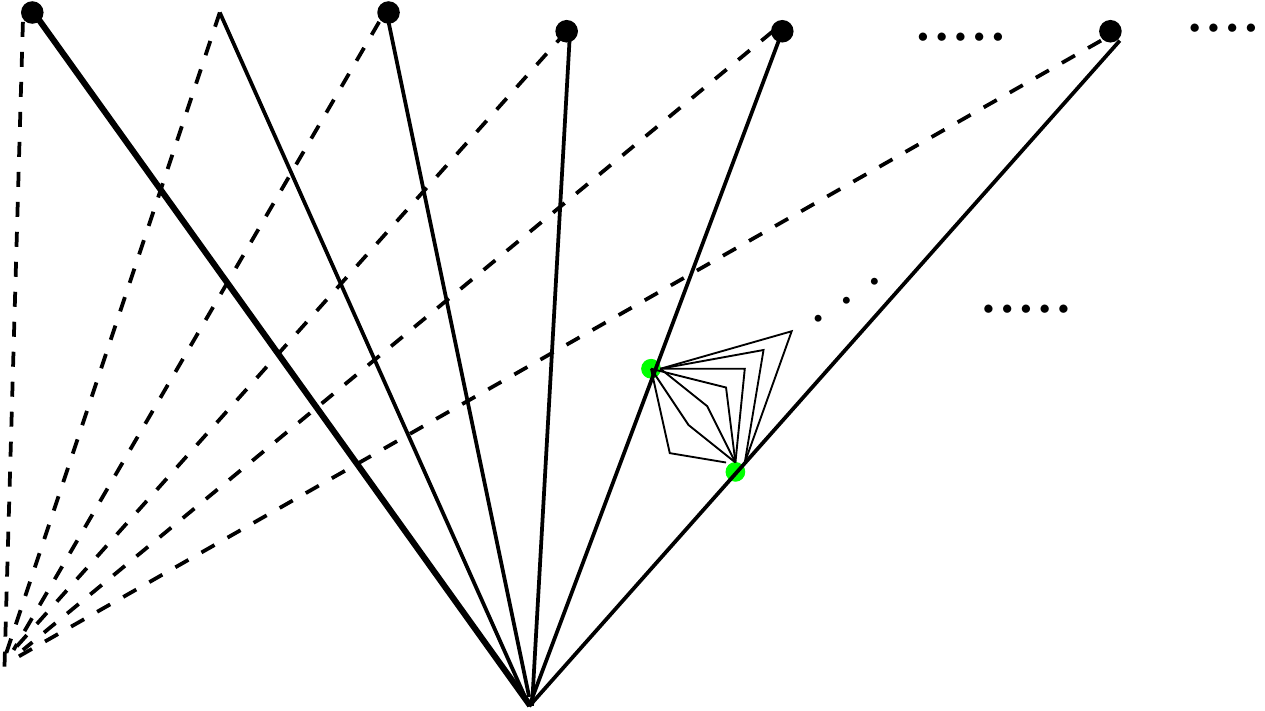}}
		\end{center}
	\end{figure}

	In 2017 Pestov \cite{Pest-Smirnov} answered this question by iterating a rational
	version of the doubled fan. He constructed a countable metrizable group acting
	continuously on a space homeomorphic to $\Q$ whose greatest equivariant compactification
	is a singleton. Here $\Q$ is the phase space. In Question~\ref{q:SmirnovQ}
	the prescribed acting group is $(\Q,+)$.
\end{remark}

\begin{example} \label{ex:BH} \cite[Section~7, Example~1]{BH96}
	Let $X=\N$ be discrete and give the monoid
	$S=\{s\in\N^{\N}:s(n)=n\text{ for all sufficiently large }n\}$ the pointwise topology.
	A basic neighborhood of $s_0$ is $O(s_0,m)=\{s\in S:s(n)=s_0(n),\ 1\le n\le m\}$.
	The natural action on $X$ is jointly continuous and every $f\in\RUC_S(X)$ is constant.
	Indeed, given $\eps>0$, choose $m$ so that $|f(sx)-f(x)|<\eps$ whenever
	$s\in O(e,m)$ and $x\in X$. For any $a,b\in X$, two elements of $O(e,m)$
	can send $m+1$ to $a$ and $b$, respectively, so $|f(a)-f(b)|<2\eps$.
	Ball and Hagler prove in the same example that every right uniformly continuous
	function for the left action of $S$ on itself is also constant.
\end{example}

\sk
\section{Sufficient conditions for \texorpdfstring{$G$}{G}-compactifiability}

\sk
$\bullet$ {\bf Locally compact $G$}

\begin{thm} \label{t:LC-Vries}  (de Vries \cite{Vr-loccom78})
	Let $G$ be a locally compact group. Then every Tychonoff $G$-space is $G$-Tychonoff.
	That is, $Tych^G=[Tych]^G$.
\end{thm}
\begin{proof}
	By Exercise~\ref{exer:K-equic}(1), a compact identity neighborhood
	acts equicontinuously for any compatible uniformity on $X$.
	Apply Theorem~\ref{l:U}.
\end{proof}

\sk
$\bullet$ {\bf Locally precompact $G$}

The following theorem gives a partial answer to Smirnov's
Question~\ref{q:SmirnovQ}.

\begin{thm} \label{t:LocPrecompMetr} \AIproofmark[OpenAI Codex]
Let $G$ be a metrizable locally precompact group. Then every metrizable $G$-space $X$
admits a proper $G$-compactification.
\end{thm}
\begin{proof}
The Raikov completion of $G$ is locally compact and metrizable. In it, a compact
symmetric identity neighborhood generates an open $\sigma$-compact subgroup $L$.
Then $L$ is second countable, and $H=G\cap L$ is dense in $L$ and open in $G$.
It suffices to compactify the $H$-action, since $\RUC_H(X)=\RUC_G(X)$ by openness
of $H$ (Remark~\ref{rf:MaxScomp}).

Let $H$ act on $L\times X$ by $h(\ell,x)=(\ell h^{-1},hx)$. Let $p\colon L\times X\to Y$
be the orbit map followed by the $T_0$-quotient, which identifies points with the same
open neighborhoods. The map $p$ is open, and $p^{-1}p(E)=HE$ for every open $E$.
Left translations on $L$ induce a continuous $L$-action on $Y$, since
$\mathrm{id}_L\times p$ is an open surjection. The map $j(x)=p(e,x)$ is an
$H$-equivariant embedding. Indeed, for open $I\subset L$ and $V\subset X$ one has
$j^{-1}p(I\times V)=(I\cap H)V$. By joint continuity, these sets give a neighborhood
base at $x$ when $I$ and $V$ range over the open neighborhoods of $e$ and $x$.
Moreover, $j(X)=p(H\times X)$ is dense in $Y$.

To prove regularity, fix an invariant open set $O\subset L\times X$ and $m\in O$.
By regularity of $L\times X$ and joint continuity, choose an open rectangle
$A=I\times V$ containing $m$, with $I$ relatively compact, and an identity
neighborhood $D$ in $H$ such that $\overline{DA}\subset O$.
If $hA$ meets $J\times X$ for a relatively compact open $J\subset L$, then
$h\in H\cap J^{-1}I$. By compactness of $\overline J^{-1}\overline I$ and density
of $H$, this set lies in finitely many left translates $h_iD$, $h_i\in H$.
Thus $\overline{HA}\cap(J\times X)\subset\bigcup_i h_i\overline{DA}\subset O$.
Such strips cover $L\times X$, so $\overline{HA}\subset O$. This closed invariant
set descends to a closed neighborhood of $p(m)$ in $p(O)$. Hence $Y$ is regular Hausdorff.

Take a base $\bigcup_n\mathcal B_n$ of $X$ with each $\mathcal B_n$ locally finite,
and a decreasing identity base $(D_k)$ in $H$. For $B\in\mathcal B_n$ put
$B[k]=\operatorname{int}\bigcap_{h\in D_k}h^{-1}B$.
Joint continuity gives $B=\bigcup_k B[k]$. As $I$ runs through a countable base
of relatively compact open sets in $L$, the sets $p(I\times B[k])$ form a base of $Y$.
For fixed $I,n,k$ they are locally finite. Indeed, on each strip $J\times X$ as above,
the finite-cover estimate with $D=D_k$ gives
\[
p^{-1}p(I\times B[k])\cap(J\times X)\subset J\times\bigcup_i h_iB
\qquad(B\in\mathcal B_n),
\]
since $D_k B[k]\subset B$. The same finite set of $h_i$ works for all $B\in\mathcal B_n$.
Local finiteness follows from that of $\mathcal B_n$ and openness of $p$.
Thus $Y$ is metrizable by the Nagata--Smirnov metrization theorem.
By Theorem~\ref{t:LC-Vries} of de Vries, $Y$ admits a proper $L$-compactification.
Composing with $j$ gives a proper $H$-compactification of $X$.
\end{proof}

\begin{remark} \label{r:LocPrecompExt}
For a uniform proof of the last step, take the compact symmetric generator
$C$ of $L$ used above and a compatible metric $\rho\leq 1$ on $Y$. Put
\[
 D(y,z)=\sup_{n\geq 0}2^{-n}\max_{t\in C^n}\rho(ty,tz),\qquad C^0=\{e\}.
\]
The metric $D\geq\rho$ is compatible since the maxima are continuous and the
weighted terms are bounded by $2^{-n}$. For $s\in C^m$ we have
$D(sy,sz)\leq 2^mD(y,z)$ since $C^n s\subseteq C^{n+m}$.
Theorem~\ref{t:myBaire} applies to the Baire group $L$, so the uniformity
induced on $X$ is $H$-quasibounded. Theorem~\ref{t:Tyc} gives
$H$-Tychonoffness. The explicit metric $j^*D$ has the further advantage
that the action on $X$ extends to a continuous $\widehat H$-action by uniform
homeomorphisms on its completion (Proposition~\ref{p:BaireCompletion}).
For Question~\ref{q:SmirnovQ}, $H=\Q$ and $\widehat H=L=\R$.

If $X$ is Lindel\"of and Tychonoff, local precompactness alone suffices for $G$.
Indeed, $L\times X$ is Lindel\"of since $L$ is $\sigma$-compact. Its continuous
image $Y$ is regular Hausdorff by the same proof, hence normal.

For metrizable locally precompact $G$ the conclusion holds also for
every \emph{paracompact Hausdorff} $X$. The proof of regularity of $Y$
above uses only regularity of $X$ and joint continuity. We show that $Y$
is paracompact. Let $\mathcal W$
be an open cover of $Y$. Fix a compact identity neighborhood $K$ in $L$
and a relatively compact open set $I$ containing $K$. By density,
$KH=L$, so $p(K\times X)=Y$.

For each $x\in X$, compactness of $K$ gives an open nbd $V_x$ of $x$
and a finite open cover $(I_{x,j})_j$ of $K$ by subsets of $I$ such that
each $p(I_{x,j}\times V_x)$ lies in a member of $\mathcal W$.
Take a locally finite open refinement $\mathcal B$ of $(V_x)_{x\in X}$.
For each $B\in\mathcal B$ choose $x$ with $B\subseteq V_x$ and write
$I_{B,j}=I_{x,j}$. With $D_k$ and $B[k]$ as in the proof of
Theorem~\ref{t:LocPrecompMetr}, put
\[
\mathcal V_k=\{p(I_{B,j}\times B[k]):B\in\mathcal B,\ j\}.
\]
Since $B=\bigcup_k B[k]$ and $p$ is open, $\bigcup_k\mathcal V_k$
is an open refinement covering $Y$.

Fix $k$. For each relatively compact open $J\subset L$ choose
$h_1,\ldots,h_m\in H$ with $H\cap J^{-1}I\subseteq\bigcup_i h_iD_k$
as above. Then for every $B,j$,
\[
p^{-1}p(I_{B,j}\times B[k])\cap(J\times X)
\subseteq J\times\bigcup_{i=1}^m h_iB.
\]
The translates on the right are locally finite as $B$ varies, and
there are only finitely many $j$ for each $B$. Thus the inverse images
are locally finite on every such strip. By openness of $p$, $\mathcal V_k$
is locally finite on $Y$. Since $Y$ is regular Hausdorff, this
$\sigma$-locally finite open refinement proves paracompactness by
E.~Michael's criterion~\cite{Michael53}. In particular $Y$ is Tychonoff,
and we finish as in Theorem~\ref{t:LocPrecompMetr}.

For the general case of Question~\ref{q:SmirnovQ} see the Notes to this chapter.
\end{remark}

\sk
$\bullet$ {\bf Locally compact $X$}

\begin{exer} \label{e:K-A}
	Let $G\times X\to X$ be a jointly continuous group action. If $K\subseteq X$ is
	compact and $A\subseteq X$ is closed with $K\cap A=\emptyset$, show that there
	exists $U\in N_e(G)$ such that $UK\cap UA=\emptyset$.
	Give a counterexample for monoid actions.
\end{exer}

\begin{thm} \label{t:LocCom-G}  (de Vries \cite{Vr-can75})
Every locally compact Hausdorff $G$-space $X$ is $G$-Tychonoff. If $X$ is noncompact, its one-point compactification is a $G$-compactification.
\end{thm}
\begin{proof}
For compact $X$ take $X$ itself. Otherwise extend the action by fixing $\infty$.
Given a compact $K\subset X$, choose a relatively compact open $O\supseteq K$.
By joint continuity and compactness there is a symmetric $U\in N_e(G)$ with $UK\subseteq O$.
Then $U(X\setminus\overline O)\cap K=\emptyset$, giving continuity at $(e,\infty)$ and hence at every $(g,\infty)$.
\end{proof}

\begin{ex} \label{ex:symmetric-alex}
Let $X$ be an infinite discrete set and let $G=S(X)$, with the pointwise topology, act naturally on $X$.
Up to equivalence its only $G$-compactifications are the Alexandrov compactification and the singleton.
\end{ex}
\begin{proof}
For $f\in\RUC_G(X)$ and $\varepsilon>0$, some finite $F\subset X$ has
$|f(gx)-f(x)|<\varepsilon$ for all $x\in X$ and all $g$ fixing $F$ pointwise.
This stabilizer is transitive on $X\setminus F$, so $f$ has a limit at $\infty$.
Thus $X\cup\{\infty\}$ is the greatest $G$-compactification.
If a factor identifies two points of $X$, double transitivity collapses $X$, and density collapses the whole factor.
If it identifies $x\in X$ with $\infty$, transitivity gives the same conclusion.
\end{proof}

\filbreak\sk
\begin{samepage}
$\bullet$ {\bf Coset $G$-space $G/H$}

\begin{exer} \label{e:G/H}
	For every coset $G$-space $X:=G/H$ the standard right uniformity $\U_r$ is the largest possible topologically compatible equiuniformity on the $G$-space $G/H$.
\end{exer}
\end{samepage}

\begin{thm} \label{t:G/H}
	\emph{(de Vries~\cite{Vr-can75})} For every closed subgroup $H$ of $G$ the coset $G$-space $G/H$ is $G$-Tychonoff.
In fact the Samuel compactification of the right uniform space $(G/H,\U_r)$ is the greatest  (proper) $G$-compactification. That is, $\beta_G (G/H)=u(G/H,\U_r)$. %
\end{thm}
\begin{proof}
Apply Exercise~\ref{e:G/H} and Theorem~\ref{t:samuel}. The uniformity $\U_r$ is compatible and separated for closed $H$.
\end{proof}

\begin{cor} \label{c:Brook} \emph{(Teleman \cite{Te}, Brook \cite{Br})}
	Every topological group $G$ is $G$-compactifiable with respect to the standard left action.
\end{cor}

Take $H=\{e\}$ in Theorem~\ref{t:G/H}. Teleman \cite{Te} obtained a proper compactification for the left translation action.
Brook \cite{Br} gave a construction of the \textit{greatest ambit} $(\beta_G G,\beta_G(e))$.
For the construction via the Samuel compactification see also
V.~Pestov~\cite[\S2.1]{Pest-rem}.
On the Stone--{\accent20 C}ech compactification $\beta G$ each left translation extends to a homeomorphism, giving a $G_d$-compactification, where $G_d$ denotes $G$ with the discrete topology.

\begin{ex} \label{ex:beta} %
	Let $G$ be a metrizable topological group which is not precompact.
	Then the canonical action $G \times \beta G \to \beta G$ is continuous iff $G$ is discrete.
\end{ex}
\begin{proof}
Suppose $G$ is nondiscrete. By nonprecompactness choose $(a_n)$ and $U_0\in N_e(G)$ with
$U_0a_n\cap U_0a_m=\emptyset$ for $n\ne m$. Choose a symmetric open $V\in N_e(G)$ with $V^2\subseteq U_0$
and $v_n\in V\setminus\{e\}$ tending to $e$. The sets $A=\{a_n:n\in\N\}$ and $B=\{v_na_n:n\in\N\}$
are disjoint and uniformly discrete, since $Va_n\cup Vv_na_n\subseteq U_0a_n$.
They are closed, so metrizability gives a continuous $f\colon G\to[0,1]$ with $f(A)=\{0\}$ and $f(B)=\{1\}$.
Then $f\notin\RUC(G)$, ruling out joint continuity on $\beta G$. The discrete case is immediate.
\end{proof}

More generally, for metrizable $G$ the action on $\beta G$ is jointly continuous iff $G$ is compact or discrete
(\cite[Lemma~2.5]{CR}, applied to $C(G)=\RUC(G)$). For every pseudocompact group $G$,
$\beta G$ is itself a topological group extending $G$ \cite[Theorem~4.1]{CR}.

\sk

\begin{question} \label{q:whenHTych}\openquestionindex{q:whenHTych}{$G$-subspaces of coset spaces}
Under which conditions is a Tychonoff $G$-space $X$ in $HTych^G$?
Equivalently, when does $(G,X)$ embed equivariantly into $(G',G'/H)$ for a topological group $G'$ containing $G$ as a topological subgroup and a closed subgroup $H$ of $G'$?
\end{question}

The following result shows that every $G$-group $X$ is naturally embedded into a coset space.

\begin{prop} \label{p:A-H} \cite[Lemma~1.1]{Me-FreeTGr96}
	Let $\alpha \colon G \times X \to X$ be a continuous action by group automorphisms and $P:=X \rtimes_{\a} G$  be the corresponding topological semidirect product. %
Then the triple $(G,X,\alpha)$ naturally is embedded into the homogeneous action $(P, P/G, \alpha_*)$, where $\alpha_*$ is the natural action of $P$ on $P /G$.
\end{prop}
\begin{proof}
The map $j\colon X\to P/G$, $j(x)=(x,e_G)G$, is a homeomorphism with inverse $(x,g)G\mapsto x$
(cf.\ \cite[Prop.~6.17(a)]{RD}). For $g\in G$ we have $(e_X,g)j(x)=(\alpha(g,x),e_G)G=j(gx)$.
\end{proof}

For $n\ge 1$ the natural action of $H(S_n)$ on the $n$-sphere $S_n$ is homogeneous and fails to be $H(S_n)$-automorphizable
(Example~\ref{ex:HnotA}, \cite[Example~3.7]{Me-FreeTGr96}).

For every compact space $X$ and the homeomorphism group $H(X)$ (compact-open topology) the natural action $H(X) \times X \to X$ is continuous (Exercise \ref{e:co}). If the action is algebraically transitive (1-orbit case) then frequently but not always $X$ can be identified with the coset $G$-space $G/H$, where $H=st(z)$ is the stabilizer subgroup of $G=H(X)$ for some point $z \in X$.
For an early study of this question see L.R.~Ford, Jr.~\cite{Ford}.
The following useful fact is a particular case of Effros's theorem.

\begin{fact} \label{f:Effros} \emph{(Effros's theorem, see e.g.~\cite{Ancel})}
	Let a Polish group $G$ act continuously and transitively on a Polish
	space $X$. Then $X$ is a coset $G$-space.
\end{fact}

\begin{exer} \label{exer:micro-transitive}\label{exer:Claim-coset}
Let $G$ act continuously and transitively on $X$. Fix $z\in X$ and let $q\colon G/st(z)\to X$ be the continuous bijection induced by the orbit map $\tilde z$. The following are equivalent.
	\begin{enumerate}
		\item $q\colon G/st(z)\to X$ is a homeomorphism;
		\item $\tilde z\colon G\to X$, $g\mapsto gz$, is open;
		\item $\tilde z$ is \textit{micro-transitive}\index[t]{micro-transitive}, that is, $\tilde z(U)=Uz\in N_z(X)$ for every $U\in N_e(G)$.
	\end{enumerate}
	Deduce that if $h\colon P\to G$ is a continuous homomorphism of
	topological groups and the induced $P$-space $X$ is a coset $P$-space,
	then $X$ is a coset $G$-space.
\end{exer}
\begin{proof}
The quotient projection is open, so (1) and (2) are equivalent. Condition (2) gives (3), and translating the neighborhood condition in (3) gives (2).
For the last assertion, $h^{-1}(U)z$ is a neighborhood of $z$ contained
in $Uz$ for every $U\in N_e(G)$. Thus (3) holds.
\end{proof}

For some other general forms of micro-transitivity see \cite{IbMe20}.

\begin{lem} \label{l:CubesH}
	Let $\tau$ be an infinite cardinal and $I^{\tau}$ be the Tychonoff cube. Then $I^{\tau}$ is a coset $H(I^{\tau})$-space.
\end{lem}
\begin{proof}
Put $Q=I^{\aleph_0}$. The Hilbert cube $Q$ is homogeneous \cite[p.~104, Theorem~4.1]{BP}.
Since $Q$ and $H(Q)$ are Polish, Fact~\ref{f:Effros} gives open orbit maps.
Their products are open, so $H(Q)^\tau$ acts openly and transitively on $Q^\tau$ (cf.\ \cite[\S5, Exercise~3]{RD}).
The coordinatewise action induces a continuous homomorphism $H(Q)^\tau\to H(Q^\tau)$.
Apply Exercise~\ref{exer:Claim-coset} and use $Q^\tau\cong I^\tau$.
\end{proof}

\begin{examples} \label{ex:H} \
	\begin{itemize}
		\item If $X$ is compact metrizable and homogeneous, then $H(X)$ is Polish and Fact~\ref{f:Effros} makes $X$ a coset $H(X)$-space.
		\item Fedorchuk \cite{Fedor} constructed a nonmetrizable homogeneous compactum which is not a coset space (see \cite[\S2.3]{Koz-homog13}).
		For the Bellamy--Porter continuum, an orbit map of its full homeomorphism group fails to be open \cite[Theorem~2]{BePo}.

		\item J.~van Mill \cite[Corollary~4.3]{Mill08} constructed a homogeneous Polish space which is not a coset space.
	\end{itemize}

\end{examples}

\begin{lem} \label{l:t-exact}
Every $X\in Tych^G$ admits a $G$-embedding into a compact $G$-space $Y$ of weight $w(X)\cdot w(G)$ on which the action is t-exact.
\end{lem}
\begin{proof}
Put $Z=X\sqcup G$, with the left regular action on $G$. By Corollary~\ref{c:Brook}, $Z$ is $G$-Tychonoff.
Theorem~\ref{t:G-Sklyarenko}(2) gives a proper $G$-compactification $Z\hookrightarrow Y$ with
$w(Z)\leq w(Y)\leq w(Z)l^u(G)=w(Z)=w(X)w(G)$.
The action on $Y$ is t-exact because its restriction to the embedded copy of $G$ is t-exact.
\end{proof}

\begin{thm} \label{t:HT=T} \cite[Corollary~2.8]{Me-FreeTGr96}
	$HTych^G=Tych^G$ for every topological group with $l^u(G)=\aleph_0$.
\end{thm}
\begin{proof}
	Combine Theorem \ref{t:bigCubes} and Lemma \ref{l:CubesH}.
\end{proof}

\begin{question} \label{q:HT=T}\openquestionindex{q:HT=T}{homogenizability of compact $G$-spaces}
Is it true that $HTych^G=Tych^G$ for every topological group $G$ \cite[Question~2.9]{Me-FreeTGr96}? Equivalently, is every compact \(G\)-space \(G\)-homogenizable?
\end{question}

For locally precompact $G$ see Corollary~\ref{c:locpre-linear}.

Note that the natural $H(X)$-action on the Bellamy--Porter continuum $X$ of Examples~\ref{ex:H} is $H(X)$-homogenizable.

\sk
$\bullet$  {\bf Compactifiability of actions by conjugations}

	Consider the action of $G$ on itself by conjugations
	$$
	\pi_c \colon G \times G \to G, (g,x) \mapsto gxg^{-1}.
	$$
Write $G_c$ for $G$ with the \textit{conjugation action} $\pi_c$.

	\begin{lem} \label{l:diag}\label{t:common} \cite{Me-FreeTGr96}
		Let $G$ be a topological group. Consider the following continuous action of $H:=G \times G$ on $G$
		$$
		H \times G \to G,  (s,t)(g)=sgt^{-1}.
		$$
		Then the Roelcke compactification $G \to \rho (G)$ is a proper $H$-compactification of $G$.
	\end{lem}
	\begin{proof}
For symmetric $V\in N_e(G)$ we have $sxt^{-1}\in VxV$ whenever $(s,t)\in V\times V$.
For fixed $s,t$ choose $W\in N_e(G)$ with $sWs^{-1},tWt^{-1}\subseteq V$.
Then $s(WxW)t^{-1}\subseteq V(sxt^{-1})V$. Thus the Roelcke uniformity $\mathcal U_{L\wedge R}$ is an equiuniformity.
It is compatible and separated, so its Samuel compactification is a proper $H$-compactification by Theorem~\ref{t:samuel}(1).
Restriction to the factors gives left and right translations
and restriction to the diagonal gives conjugation.
	\end{proof}

\begin{cor} \label{t:Roelcke}
	The Roelcke compactification is a proper $G$-compactification of $G_c$
	(the conjugation action), hence a $G$-factor of $\beta_G(G_c)$.
	In particular, $\UC(G)\subseteq\RUC(G_c)$.
\end{cor}

\begin{exer} \label{ex:roelcke-greatest}
	\ben
	\item Show that $\rho(G)$ is the greatest $(G\times G)$-compactification
	of $G$ for the action in Lemma~\ref{l:diag}.
	\item Show that it need not be the greatest $G$-compactification
	for conjugation, even for $G=\R$.
	\item Deduce that the canonical map $\beta_G(G_c)\to\rho(G)$
	need not be injective.
	\een
\end{exer}

	\begin{remark} \label{r:semid}
		Let $G$ act continuously by automorphisms on a topological group $X$ and put $P=X\rtimes_\alpha G$, where $\alpha$ denotes the action.
		Identify $X$ and $G$ with their natural copies in $P$. Then $X$ is normal in $P$ and
		$(e_X,g)(x,e_G)(e_X,g)^{-1}=(\alpha(g,x),e_G)$, so $\alpha$ is a subaction of conjugation on $P$.
	\end{remark}

	\begin{cor} \label{c:aut}
		Let $G$ and $X$ be Hausdorff topological groups and let $\alpha\colon G\times X\to X$ be a continuous action by automorphisms.
		Then the $G$-space $X$ is $G$-compactifiable and admits a proper Banach representation in the sense of Definition~\ref{d:repr}.
	\end{cor}
	\begin{proof}
		By Remark~\ref{r:semid} and Corollary~\ref{t:Roelcke}, the closure of $X$ in $\rho(X\rtimes_\alpha G)$ is a proper $G$-compactification.
		Now apply Corollary~\ref{c:representability}.
	\end{proof}

\sk
$\bullet$ {\bf d-open actions}\index[t]{d-open action}
\sk

A map $f\colon X\to Y$ is \textit{d-open}\index[t]{d-open} if $f(O)\subseteq\operatorname{int}\overline{f(O)}$ for every open $O\subseteq X$.
An action is \textit{d-open} (respectively, \textit{open}) if every orbit map $\tilde x\colon G\to X$ is d-open (respectively, open).

\begin{prop} \label{l:Usp} \cite[Lemma~8]{Usp-Dugundji}
	Let $\pi\colon  G \times X \to X$ be a continuous d-open action of a topological group $G$ on a Tychonoff space $X$. %
	Then $X$ is $G$-Tychonoff.
\end{prop}
\begin{proof}
For each open $U\in N_e(G)$ put $P_U(x)=\operatorname{int}\overline{Ux}$.
Since $Ux\subseteq P_U(x)$, the sets $P_U(x)$ form an open cover $P_U$.
For symmetric open $V$ with $V^3\subseteq U$ we have $\operatorname{St}(x,P_V)\subseteq P_U(x)$.
Indeed, if $x\in P_V(y)$, the neighborhood $P_V(x)$ meets $Vy$.
Hence $y\in V P_V(x)\subseteq P_{V^2}(x)$, so $Vy\subseteq P_U(x)$ and $P_V(y)\subseteq P_U(x)$.
Iterating this point-star inclusion gives star refinements. Regularity and continuity of the orbit maps give arbitrarily small $P_U(x)$ at each $x$.
Thus the covers define a compatible separated uniformity. It is an equiuniformity since
$gP_U(x)=P_{gUg^{-1}}(gx)$ and $Ux\subseteq P_U(x)$. Now apply Theorem~\ref{t:samuel}(1).
\end{proof}

K.L.~Kozlov proved that these covers generate the greatest equiuniformity on $X$, and its Samuel compactification is $\beta_G X$
\cite[Theorem~1(2)--(3)]{Koz-homog13}. By K.L.~Kozlov and V.A.~Chatyrko, separate continuity suffices in Proposition~\ref{l:Usp}, since a separately continuous d-open action is jointly continuous \cite[Assertion~2]{Koz-Chat10}.
Every d-open action of a Polish group is open \cite{Ancel}, and K.L.~Kozlov proved the same for every {\accent20 C}ech-complete group \cite[Theorem~3]{Koz-homog13}.

\begin{thm} \label{t:Uspd} \cite[Lemma~3]{Usp-Haydon87}, \cite[Lemma~3]{Ancel}, \cite[Lemma~9 and Proposition~8]{Usp-Dugundji}
	Let $G$ act continuously and transitively on a Tychonoff space $X$. If $X$ is a Baire space and $l^u(G)=\aleph_0$, then $X$ is $G$-Tychonoff.
\end{thm}
\begin{proof}
Fix $z\in X$ and $U\in N_e(G)$. Choose a symmetric open $V\in N_e(G)$ with $V^2\subseteq U$.
There is a countable $A\subseteq G$ with $AV=G$. Since $X=\bigcup_{a\in A}aVz$ is Baire,
$\overline{aVz}$ has nonempty interior for some $a$, and hence so does $\overline{Vz}$.
Choose $vz\in Vz\cap\operatorname{int}\overline{Vz}$. Then
$z\in v^{-1}\operatorname{int}\overline{Vz}\subseteq\operatorname{int}\overline{Uz}$.
Translating this neighborhood condition gives d-openness of every orbit map. Apply Proposition~\ref{l:Usp}.
\end{proof}

The examples of J.~van Mill~\cite[Remark~3.4]{Mill09} and V.~Pestov
(Remark~\ref{r:PestSmirnov}) have several orbits. The transitive example
in Theorem~\ref{q:Furst-Sc} below shows that the Baire hypothesis on $X$
in Theorem~\ref{t:Uspd} is essential even for Polish $G$.

By Theorem~\ref{t:G/H} of J.~de Vries, $G/H$ is
$G$-Tychonoff for every closed subgroup $H$ of a topological group $G$.
For continuous transitive actions on Tychonoff spaces $X$, the following
three questions arose.
\begin{enumerate}
\item \label{q:Furst-Sc:original}
Furstenberg and Scarr \cite[Question~2.6]{Me-opit07} asked whether
$X$ must be $G$-Tychonoff. One may already ask this for separable
metrizable $X$.
\item \label{q:Furst-Sc:Pestov}
Pestov \cite[Section~6.8]{Pest-Smirnov} asked whether $\beta_G X$
can be a singleton for a nontrivial $X$.
\item \label{q:Furst-Sc:vanMill}
J.~van Mill \cite[Question~3.5]{Mill09} asked whether $X=\Q$ with its
usual topology must admit a proper $G$-compactification for Polish $G$.
\end{enumerate}
The following theorem answers (\ref{q:Furst-Sc:original}) and
(\ref{q:Furst-Sc:vanMill}) negatively and (\ref{q:Furst-Sc:Pestov})
affirmatively.

\begin{thm} \label{q:Furst-Sc} \AIproofmark[OpenAI Codex]
There is a continuous transitive action of a countable metrizable group $G$ on $X=\Q$ with its usual topology such that $\beta_G X$ is a singleton. There is also such an action with $G$ Polish.
\end{thm}
\begin{proof}
Start with Pestov's action $H\curvearrowright D$ from Remark~\ref{r:PestSmirnov}.
Here $D$ is homeomorphic to $\Q$, every continuous $H$-map from $D$ to a
compact Hausdorff $H$-space is constant, and $H$ has the topology of pointwise
convergence on the underlying discrete set of $D$ \cite[Sections~5.2--5.4]{Pest-Smirnov}.
We may take $H$ countable by passing to a countable dense subgroup. Indeed,
for $f\in C_b(D)$ and $\varepsilon>0$, the condition
$|f(hd)-f(d)|\leq\varepsilon$ for all $d\in D$ is closed in $h$.
Thus the dense subgroup and $H$ have the same right uniformly continuous
functions on $D$.

Uspenskij~\cite[p.~187]{Usp-hom83} obtains a homogeneous space by permuting
coordinates in the space of all maps $u\colon I\to D$ for which every fiber
$u^{-1}(d)$, $d\in D$, has the cardinality of the infinite index set $I$.
Here we take $I=\N$, fix one such sequence $a=(a_n)$, and give the set of its
finite modifications
\[
 X=\{x\in D^\N:x_n=a_n\text{ for all but finitely many }n\}
\]
the subspace topology. Then $X$ is countable and metrizable. Every basic
neighborhood leaves some coordinate unrestricted, so $X$ has no isolated
points. By Sierpi\'nski's theorem, $X$ is homeomorphic to $\Q$.
For $x\in X$ and $d\in D$, the sets $a^{-1}(d)$ and $x^{-1}(d)$ are both
countably infinite. Matching these fibers for every $d$ gives a permutation
$\sigma_x$ of $\N$ taking $a$ to $x$ by permuting coordinates. It maps $X$
onto itself, since it preserves finite differences.

\emph{The Polish group.} Choose a countable $H$-invariant base $\Bcal$ for
$D$ whose members have open setwise stabilizers. To obtain it, given
$d\in O$ with $O$ open, use joint continuity and the open subgroup base of
$H$ to choose an open subgroup $V\leq H$ and an open neighborhood $W$ of
$d$ with $VW\subset O$. The open set $VW$ is stabilized by $V$. By second
countability, a countable family of these sets is a base. Adjoin all its
$H$-translates, using countability of $H$.

Let $\Ccal$ be the countable subbase of $X$ consisting of the cylinders
$C(n,U)=\{x\in X:x_n\in U\}$, where $U\in\Bcal$. Give the permutation
groups of $X$ and $\Ccal$ the pointwise topology on the respective discrete
sets. Let $G$ consist of all pairs $(p,q)$ in their product satisfying
\[
 x\in C\quad\Longleftrightarrow\quad p(x)\in q(C)
 \qquad(x\in X,\ C\in\Ccal).
\]
For fixed $x,C$ this condition is clopen, so $G$ is a closed subgroup of a
Polish group and is Polish. It acts jointly continuously on $X$ in its
original topology. Indeed, if $g x\in C$, then $g^{-1}C$ is a subbasic
neighborhood of $x$, and the open neighborhood
$\{g'\in G:g'(g^{-1}C)=C\}$ of $g$ sends $g^{-1}C$ into $C$.

Every $\sigma_x$ permutes the cylinders and hence acts as an element of $G$,
so the action is transitive. The copy of $H$ acting in coordinate $n$ also
permutes the cylinders. Its homomorphism into $G$ is continuous on both
permutation factors. To fix a point $x$ it suffices to fix $x_n$ in $D$.
To fix $C(n,U)$ it suffices to stabilize $U$ setwise, and cylinders in all
other coordinates are fixed. These stabilizers are open in $H$.

\emph{The countable metrizable group.} Let $G_0$ be the subgroup of $G$
generated by the $\sigma_x$ and the coordinate copies of $H$, with the
subspace topology. It is countable and metrizable, and acts transitively.
For any continuous $G_0$-map $f\colon X\to K$ into a compact Hausdorff
$G_0$-space, fix $x\in X$ and $n\in\N$. Write $x[n,d]$ for $x$ with its
$n$-th coordinate replaced by $d$. The map $d\mapsto f(x[n,d])$ is a
continuous $H$-map for the $n$-th coordinate homomorphism $H\to G_0$, which
is continuous. By Pestov's result this map is constant. Any two points of
$X$ differ in finitely many coordinates, so $f$ is constant.
Hence $\beta_{G_0}X$ is a singleton and, by restriction, so is $\beta_G X$.
\end{proof}

\sk
\section{Gromov compactifications} \label{s:Grom}
\sk

This section is based on joint work with T.~Ibarluc\'ia. In
Theorems~\ref{t:Urys} and~\ref{t:Urys_1} we give a direct proof of the
compactification results for the Urysohn spaces~\cite[Theorems 3.6 and 3.7]{IbMe20}.
\sk

\subsection{Space of types}

Let $(X,d)$ be a nonempty metric space. Denote by $\Lip_1(X)$ the space of all
real-valued $1$-Lipschitz functions on $X$ with the topology of pointwise
convergence. Fix $o\in X$. The sets
\[
 K_n:=\{f\in\Lip_1(X): |f(o)|\le n\},\qquad n\in\N,
\]
are compact. Indeed, they are closed in $\R^X$ and $|f(z)|\le n+d(o,z)$
for $f\in K_n$. Their interiors cover $\Lip_1(X)$, which is thus locally
compact and $\sigma$-compact. If $D$ is a countable dense subset of $X$,
restriction identifies $\Lip_1(X)$ with the closed subspace $\Lip_1(D)$ of
$\R^D$. Indeed, each $f\in\Lip_1(D)$ extends uniquely to $X$, and the common
Lipschitz bound gives continuity of the extension map. Thus $\Lip_1(X)$ is
Polish whenever $X$ is separable.

The map $t\colon X\to\Lip_1(X)$, $x\mapsto d(x,\cdot)$, is a topological
embedding. Indeed, convergence to $t(x)$ at the coordinate $x$ already
implies convergence to $x$ in $X$. The closure $T(X):=\cl(t(X))$ is the
\textit{space of types} on $(X,d)$, useful in Banach space theory~\cite{Garling}.

For an isometric action of a topological group $G$ on $(X,d)$, continuity of
the orbit maps implies joint continuity, since
$d(gx,g_0x_0)\le d(x,x_0)+d(gx_0,g_0x_0)$.

\begin{prop} \label{p:typ}
	Let $d$ be a compatible $G$-invariant metric on a $G$-space $X$. Then
	$\Lip_1(X)$ and $T(X)$ are locally compact $\sigma$-compact $G$-spaces
	under the action $(gf)(z)=f(g^{-1}z)$, and $t$ is a topological $G$-embedding.
\end{prop}
\begin{proof}
	The pointwise uniformity $\U_p$ on $\Lip_1(X)$ is generated by the
	pseudometrics $p_z(f_1,f_2):=|f_1(z)-f_2(z)|$, $z\in X$. Since
	\[
	p_z(gf,f)\le d(g^{-1}z,z),\qquad
	p_z(gf_1,gf_2)=p_{g^{-1}z}(f_1,f_2),
	\]
	the action is $\U_p$-bounded and $\U_p$-saturated, hence equiuniform
	and continuous. Clearly $t(gx)=gt(x)$, so $T(X)$ is $G$-invariant.
\end{proof}

\subsection{Gromov compactification}

Let $(X,d)$ be a metric space. Denote by $\U_{w,d}$ the initial uniformity
on $X$ generated by the family $X^d:=\{f_z:z\in X\}$, where $f_z(x):=d(z,x)$.
Equivalently, it is generated by the pseudometrics
\[
d_z(x,y):=|d(z,x)-d(z,y)|,\qquad z\in X.
\]
Thus $\U_{w,d}$ is the uniformity induced by $t\colon X\to T(X)$ from the
pointwise uniformity $\U_p$. Since $d_z\le d$ and $t$ is a topological
embedding, $\U_{w,d}\subset\U_d$ and $top(\U_{w,d})=top(\U_d)$.
We call $\U_{w,d}$ the \textit{$d$-weak uniformity}.

\sk
If $d$ is bounded, then $\U_{w,d}$ is precompact and its completion is
$T(X)\subset [0,\diam(X)]^X$. By the Stone--Weierstrass theorem the
corresponding algebra $\A_{w,d}$ is the uniformly closed unital subalgebra
of $\Unif(X,d)$ generated by $X^d$. Here $\Unif(X,d)$ denotes the algebra
of bounded $d$-uniformly continuous functions on $X$. The resulting
compactification $\g\colon X\to\g X$ is called \textit{Gromov's compactification}
\index[t]{Gromov's compactification}of $(X,d)$ (see~\cite{Akin,Me-opit07,Me-c_018}).
If $X$ is separable, so is $\A_{w,d}$, since $\|f_z-f_w\|_\infty=d(z,w)$.
Hence $\g X$ is metrizable.

\begin{defin} \label{d:Gr-comp}
	For an arbitrary metric space $(X,d)$, \textit{Gromov's compactification}
	$\g\colon X\to\g X$ is the Samuel compactification of $(X,\U_{w,d})$.
	The functions $f_z\colon X\to[0,\infty)$ generating $\U_{w,d}$ need
	not be bounded.
\end{defin}

\begin{thm} \label{t:Gr-comp}
	Let $\pi\colon G\times X\to X$ be a continuous action and $d$ a
	compatible $G$-invariant metric on $X$.
	\begin{enumerate}
		\item $\U_{w,d}$ is an equiuniformity and
		$\g\colon X\to\g X$ is a proper $G$-compactification.
		\item For every $a\in X$ the ambit $\g_a\colon G\to\Gamma_a$,
		$\g_a(g)=\g(ga)$, where $\Gamma_a:=\cl(\g(Ga))\subset\g X$,
		is a factor of the Roelcke compactification $\rho\colon G\to\rho(G)$.
		\item If $\pi$ has a dense orbit, then $\g X$ is a $G$-factor of $\rho(G)$.
	\end{enumerate}
\end{thm}
\begin{proof}
	(1) By Proposition~\ref{p:typ}, $\U_{w,d}$ is the pullback by the
	$G$-embedding $t$ of the equiuniformity $\U_p$. Now apply
	Theorem~\ref{t:samuel}(1) (see also~\cite{Me-sing89,Me-opit07}).

	(2) The orbit map $g\mapsto ga$ into $(X,\U_{w,d})$ is right uniformly
	continuous by (1). It is also left uniformly continuous since
	$d(ga,gua)=d(a,ua)$ and $\U_{w,d}\subset\U_d$. Thus $\g_a$ is
	Roelcke uniformly continuous and extends to a continuous $G$-map
	from $\rho(G)$ onto $\Gamma_a$.

	(3) If $Ga$ is dense in $X$, then $\Gamma_a=\g X$.
\end{proof}

In particular, a $G$-space admitting a compatible $G$-invariant metric is
$G$-Tychonoff (Ludescher and de Vries~\cite{Lud-Vr80}, see
Corollary~\ref{c:LudVr}).

\begin{prop} \label{p:S-Gr}
	Let $H$ be an infinite-dimensional Hilbert space. The inclusion
	$\nu\colon S_H\to B_H$ of the unit sphere into the unit ball with
	the weak topology is equivalent to the Gromov compactification of
	$S_H$ with its norm metric.
\end{prop}
\begin{proof}
	For $u,z\in S_H$ we have
	$\operatorname{Re}\langle u,z\rangle=1-\frac12\|u-z\|^2$.
	Hence, for $u,v,z\in S_H$,
	\[
	\rho_z(u,v):=|\operatorname{Re}\langle u-v,z\rangle|\le 2d_z(u,v),
	\qquad d_z(u,v)\le\sqrt{2\rho_z(u,v)}.
	\]
	As the $\rho_z$ generate the weak uniformity on $S_H$, it coincides
	with $\U_{w,d}$ (see~\cite[Proposition 2.7]{IbMe20}).
	Given $u\in B_H$ and finitely many $z_i\in H$, add to $u$ a vector
	of norm $\sqrt{1-\|u\|^2}$ orthogonal to $u$ and all $z_i$.
	The resulting unit vector has the same inner products with the $z_i$
	as $u$. Thus $S_H$ is weakly dense in the weakly compact ball $B_H$,
	which is therefore its completion for $\U_{w,d}$.
\end{proof}

\sk
\subsection{Equivariant compactifications of Urysohn spaces}
\sk

\begin{example} \label{ex:St}
	Let $H$ be a separable infinite-dimensional Hilbert space and $G:=U(H)$
	its unitary group (orthogonal group in the real case) with the strong
	operator topology. Stoyanov~\cite{DPS,Sto} proved that the greatest
	$G$-compactification of $S_H$ is equivalent to the inclusion of $S_H$
	into the weakly compact unit ball $B_H$.
\end{example}

Stoyanov's example leads to the following questions.

\begin{question} \  \label{q:list1}\openquestionindex{q:list1}{metrizability of $\beta_G X$ and comparison with $\g X$}
\begin{itemize}
\item[(a)] For which natural Polish $G$-spaces $X$ is $\beta_G X$ metrizable?
\item[(b)] For which natural isometric actions of Polish groups on
metric spaces $(X,d)$ is the Gromov compactification equivalent to
$\beta_G X$?
\end{itemize}
\end{question}

As Stoyanov's example shows, the maximal $G$-compactification of a noncompact
Polish space may be metrizable for dynamically massive actions. Recall that
the Stone--{\accent20 C}ech compactification of a noncompact Polish space is never
metrizable.

By Proposition~\ref{p:S-Gr}, Stoyanov's compactification is also the Gromov
compactification of $S_H$. For the next two examples take $G$ to be the group of
surjective linear isometries with the strong operator topology. For the unit
sphere of the Gurarij space, the maximal $G$-compactification is metrizable
but differs from the Gromov compactification~\cite[Theorem 4.11]{IbMe20}.
For $L^p[0,1]$, $1<p<\infty$, $p\ne 2$, the inclusion of the unit sphere
into the weak unit ball gives neither the greatest equivariant nor the
Gromov compactification~\cite[Theorem 4.12]{IbMe20}.

We denote by $\mathbb{U}$ the \textit{Urysohn space}. It is the unique
ultrahomogeneous Polish metric space universal for Polish metric spaces.
Its diameter $1$ analogue $\mathbb{U}_1$\index[s]{$\mathbb{U}_1$ Urysohn sphere},
the \textit{Urysohn sphere}\index[t]{Urysohn sphere}, is the unique
ultrahomogeneous Polish metric space of diameter $1$ universal for Polish
metric spaces of diameter at most $1$. Both spaces are finitely injective
with the respective diameter bounds. The isometry group $\Is(\mathbb{U}_1)$
with the pointwise topology is a universal Polish group. It is Roelcke
precompact, whereas $\Is(\mathbb{U})$ is not (see Uspenskij~\cite{Usp-sub}).

Pestov \cite[\S6.7]{Pest-Smirnov} asked whether the greatest
equivariant compactification of the Urysohn sphere coincides with
its Gromov compactification. Ibarluc\'ia and Megrelishvili~\cite{IbMe20}
answered this question affirmatively (Theorem~\ref{t:Urys} below).
For $\mathbb U_1$ the greatest equivariant compactification is
metrizable, whereas for $\mathbb U$ it contains a copy of $\beta\N$
(Corollaries~\ref{c:conclusion} and~\ref{c:Urys}).

\begin{remark}\label{r:universal-Urysohn}
	Every metric space $X$ of diameter at most $1$ embeds isometrically
	into a complete, finitely injective, ultrahomogeneous metric space of
	diameter $1$ and weight $\max\{w(X),\aleph_0\}$
	(Uspenskij~\cite[Theorem 5.1]{Usp-sub}).
\end{remark}

\begin{defin} \label{d:finite-injectivity} (see, for example,~\cite{Pe-nbook,Mel-07})
	Let $(X,d)$ be a metric space.
	\begin{enumerate}
		\item $X$ is \textit{ultrahomogeneous}\index[t]{ultrahomogeneous}
		if every isometry between finite subsets of $X$ extends to a
		surjective isometry of $X$.
		\item Let $\diam(X)\le D$, where $D=1$ or $D=\infty$.
		We say that $X$ is \textit{finitely injective} with diameter bound $D$
		if for every finite $A\subset X$ and every one-point metric extension
		$A'$ of $A$ with $\diam(A')\le D$, the inclusion of $A$ in $X$
		extends to an isometric embedding of $A'$ into $X$.
		\item A function $\varphi\colon X\to[0,\infty)$ is a
		\textit{Kat{\accent20 e}tov function}\index[t]{Katetov function@Kat{\accent20 e}tov function}
		if
		\[
		|\varphi(x)-\varphi(y)|\le d(x,y)\le\varphi(x)+\varphi(y)
		\qquad (x,y\in X).
		\]
		Denote the set of all such functions by $E(X)$.
	\end{enumerate}
\end{defin}

The distance functions $f_z=d(z,\cdot)$ are the \textit{elementary
Kat{\accent20 e}tov functions}. Thus $t$ identifies $X$ with $X^d\subset E(X)$.
For the Urysohn sphere we have
\begin{equation} \label{eq:ElKat}
\mathbb{U}_1^d=\{f_z=d(z,\cdot)\colon \mathbb{U}_1\to[0,1]: z\in\mathbb{U}_1\}.
\end{equation}

\begin{lem} \label{l:Katetov} (see, for example,~\cite{Pe-nbook})
	A function $\varphi\colon X\to[0,\infty)$ belongs to $E(X)$ if and only if
	$\varphi=d(b,\cdot)|_X$ for some metric space $X\cup\{b\}$ extending $X$,
	where $b$ may belong to $X$. If $\diam(X)\le D$, the extension has
	diameter at most $D$ precisely when $\varphi\le D$.
\end{lem}
\begin{proof}
	The Kat{\accent20 e}tov inequalities are the triangle inequalities involving $b$.
	If $\varphi>0$ everywhere, adjoin a new point $b$. If $\varphi(a)=0$,
	then $\varphi=d(a,\cdot)$ and we take $b=a$.
\end{proof}

\begin{thm} \label{t:Urys}\label{q:Pest17}
	Let $(\mathbb{U}_1,d)$ be the Urysohn sphere and let $G=\Is(\mathbb{U}_1)$
	carry the pointwise topology. Then the greatest $G$-compactification of
	$\mathbb{U}_1$ is the Gromov compactification of $(\mathbb{U}_1,d)$.
\end{thm}
\begin{proof}
	Put $X=\mathbb{U}_1$. For finite $\emptyset\ne F\subset X$ and
	$x,y\in X$ we claim that
	\[
	\min_{\substack{g\in G\\gx=y}}\ \max_{z\in F}d(gz,z)
	=\Delta_F(x,y):=\max_{z\in F}|d(x,z)-d(y,z)|.
	\]
	Indeed, if $gx=y$, then
	$|d(x,z)-d(y,z)|=|d(y,gz)-d(y,z)|\le d(gz,z)$.

	To attain this bound, embed $F\cup\{p\}$, for $p=x,y$, in
	$\ell_\infty(F)$ by
	\[
	j_p(t):=\bigl(d(t,z)-d(p,z)\bigr)_{z\in F}.
	\]
	Each $j_p$ is $1$-Lipschitz. Of any two distinct points of its domain,
	at least one belongs to $F$, and the corresponding coordinate realizes
	their distance. Thus $j_p$ is an isometry. Moreover, $j_x(x)=j_y(y)=0$
	and $\|j_x(z)-j_y(z)\|_\infty=\Delta_F(x,y)$ for every $z\in F$.

	On the union of the two images, which may overlap, truncate the sup metric at $1$.
	As $\Delta_F(x,y)\le 1$, this preserves both copies and the distances
	between corresponding points. By repeated application of finite injectivity, $j_y^{-1}$
	extends to an isometric embedding $h$ of the union into $X$.
	By ultrahomogeneity, $h\circ j_x$ extends to some $g\in G$.
	Then $gx=y$ and $d(gz,z)=\Delta_F(x,y)$ for every $z\in F$.

	For the basic neighborhoods
	$V_{F,r}:=\{g\in G:\max_{z\in F}d(gz,z)<r\}$ of $e$, $r>0$, we get
	\[
	V_{F,r}x=\{y\in X:\Delta_F(x,y)<r\}.
	\]
	Hence the orbit maps are open and the right uniformity of
	$X\simeq G/G_x$ coincides with $\U_{w,d}$
	(Exercises~\ref{exer:micro-transitive} and~\ref{e:G/H}).
	By Theorem~\ref{t:G/H} and Definition~\ref{d:Gr-comp},
	both $\beta_G X$ and $\g X$ are the Samuel compactification
	of this uniformity.
\end{proof}

\begin{thm} \label{t:Urys_1}
	Let $(\mathbb{U},d)$ be the Urysohn space and let $G=\Is(\mathbb{U})$
	carry the pointwise topology. Then the greatest $G$-compactification of
	$\mathbb{U}$ is the Gromov compactification of $(\mathbb{U},d)$.
\end{thm}
\begin{proof}
	Use the proof of Theorem~\ref{t:Urys} with $X=\mathbb{U}$ and the
	untruncated sup metric.
\end{proof}

The same argument applies to any ultrahomogeneous, finitely injective metric
space with the corresponding diameter bound, without assuming completeness
or separability. In the two Polish cases above, the coset space identification
also follows from Effros's theorem (Fact~\ref{f:Effros}).

\begin{cor} \label{c:conclusion}
	Let $X=\mathbb{U}_1$ and $G=\Is(X)$.
	\begin{itemize}
		\item [(A)] The map $t$ extends to a $G$-isomorphism of $\beta_G X$ onto
		$T(X)=\{\varphi\in E(X):\varphi\le 1\}$ in the topology of
		pointwise convergence.
		\item [(B)] $\beta_G X$ is metrizable and $\RUC_G(X)$ is the
		uniformly closed unital algebra generated by the elementary
		Kat{\accent20 e}tov functions in~\eqref{eq:ElKat}.
		\item [(C)] Every bounded right uniformly continuous real function on
		$X\simeq G/G_a$, $a\in X$, is a uniform limit of polynomials in
		the functions $f_z$, $z\in X$.
	\end{itemize}
\end{cor}
\begin{proof}
	By Theorem~\ref{t:Urys}, $\beta_G X\simeq\g X\simeq T(X)$.
	The set in (A) is closed in $[0,1]^X$ and contains $t(X)$.
	Conversely, by Lemma~\ref{l:Katetov} and finite injectivity, the
	restriction of each such $\varphi$ to any finite subset of $X$
	agrees with a distance function. Hence $\varphi\in T(X)$
	(see also~\cite[Example 4.8(4)]{IbMe20}).
	Now (B) follows from the description of $\A_{w,d}$ and the
	separability of $X$. Part (C) follows from (B) and
	Theorem~\ref{t:G/H}.
\end{proof}

\begin{cor} \label{c:Urys}\label{r:nonMetr}
	For $G=\Is(\mathbb{U})$, the compactification
	$\beta_G\mathbb{U}\simeq\g\mathbb{U}$ contains a copy of $\beta\N$
	and is not metrizable.
\end{cor}
\begin{proof}
	Apply Theorem~\ref{t:Urys_1} and Exercise~\ref{ex:gromov-metrizable} below.
\end{proof}

\begin{exer} \label{ex:gromov-metrizable} (cf.~\cite[Remark~2.4]{IbMe20})
	Let $(X,d)$ be a nonempty metric space. Show that the Gromov
	compactification $\g X$ is metrizable iff $X$ is separable and $d$
	is bounded. If $d$ is unbounded, show that $\g X$ contains a copy of $\beta\N$.
\end{exer}

\sk
\section{Uniform \texorpdfstring{$G$}{G}-spaces}

We give a uniform version of condition (U) of Section~\ref{s:ActCompl}.
Quasiboundedness generalizes both uniform equicontinuity and boundedness.
Throughout this section a uniformity on a given topological space is understood
to be compatible unless otherwise indicated.

\begin{defin} \label{d:qb} (Quasiboundedness was introduced in \cite{Me-EqComp84,Me-diss85}.
	See also \cite{Me-Quasib87} and \cite[Definition~2.2]{Me-FragmCont98}.)
	Let $\pi\colon  G \times X \to X$ be an action of a topological group $G$ on a set $X$.
	\ben
	\item
	A uniformity $\U$ on $X$ is \emph{$\pi$-uniform at $e$} (or \emph{quasibounded}),
	and $\pi$ is \emph{$\U$-quasibounded}, if
	$$
	\forall \eps \in \U \ \exists U \in N_{e} \  \exists \delta \in \U   \ \ (ux,uy  ) \in \eps \ \ \ \ \forall (x,y) \in \delta \ \forall u \in U.
	$$
	We call $\U$ \emph{$\pi$-uniform}\index[t]{$\pi$-uniform} and $\pi$ \emph{$\U$-uniform} if, for every $g_0\in G$,
		$$
	\forall \eps \in \U \ \exists U \in N_{g_0} \  \exists \delta \in \U   \ \ (ux,uy  ) \in \eps \ \ \ \ \forall (x,y) \in \delta \ \forall u \in U.
		$$
	This is equivalent to quasiboundedness and saturation. Indeed, for the converse
	apply quasiboundedness to the entourage $g_0^{-1}\eps$ and use a neighborhood of the form $g_0U$.
	\item
	Denote by $\mathrm{Unif}^G$\index[s]{$\rm{Unif}^G$} the class of triples $(X,\U,\pi)$
	where $(X,\U)$ is a Hausdorff uniform space and $\pi$ is a jointly continuous $\U$-uniform action.
	\een
	For a semigroup action we use the second condition in (1) at every $s_0\in S$
	to define $\pi$-uniformity, and define $\mathrm{Unif}^S$ as in (2).
\end{defin}

Both $\mathrm{Unif}^G$ and $\mathrm{EUnif}^G$ are closed under products and $G$-subspaces.

\begin{lem} \label{l:BisQB}
	Every $\U$-bounded $G$-action is $\U$-quasibounded and $\mathrm{EUnif}^G\subseteq\mathrm{Unif}^G$.
\end{lem}
\begin{proof}
	Choose a symmetric $\eta\in\U$ with $\eta^3\subseteq\eps$. For $u$ sufficiently
	near $e$ and $(x,y)\in\eta$, the pairs $(ux,x),(x,y),(y,uy)$ belong to $\eta$.
	The second assertion follows by saturation and Exercise~\ref{e:easy}(1).
\end{proof}

\begin{exer} \label{l:q-cont}
	Let $\pi\colon G\times X\to X$ be a $\U$-quasibounded action by continuous
	translations. Show that $\pi$ is jointly continuous iff the orbit maps
	$\pi_y\colon G\to X$ are continuous at $e$ for all $y$ in some dense subset $Y\subseteq X$
	(see \cite[Lemma~1.5]{Me-sing89}).
\end{exer}

\begin{exer} \label{e:simple-qb}
	Let $G$ act on a Hausdorff uniform space $(X,\U)$ with continuous orbit maps.
	\begin{enumerate}
		\item If $\U=u(d)$ for a $G$-invariant metric $d$, then $(X,u(d))\in\mathrm{Unif}^G$.
		\item More generally, if $\U$ is saturated and some $V\in N_e$ acts uniformly
		equicontinuously on $(X,\U)$, then $(X,\U)\in\mathrm{Unif}^G$.
		In particular, this holds if $G$ acts uniformly equicontinuously.

	\end{enumerate}
\end{exer}

For a quasibounded action which is not bounded see Exercise~\ref{exer:IBU}.

\sk
\begin{thm} \label{l:completion2} (Completion Theorem)
	Let $\pi\colon S\times X\to X$ be a separately continuous $\U$-uniform
	action of a topological semigroup $S$ on a Hausdorff uniform space $(X,\U)$.
	Then $\pi$ extends uniquely to a jointly continuous $\widehat{\U}$-uniform
	action $\widehat\pi\colon S\times\widehat X\to\widehat X$ on the completion.
	In particular, $\mathrm{Unif}^S$ is closed under completion.
	The same holds for $\mathrm{EUnif}^S$.

\end{thm}
\begin{proof}
	Each translation extends uniquely to a uniform map on $\widehat X$.
	The action law follows by density. Fix $s_0\in S$ and $\eps\in\widehat{\U}$.
	Choose a closed symmetric entourage $E$ with $E^3\subseteq\eps$.
	By $\pi$-uniformity there are $U\in N_{s_0}$ and an open entourage
	$D\in\widehat{\U}$ such that $(sa,sb)\in E$ for $s\in U$ and $(a,b)\in D\cap X^2$.
	Since $D\cap X^2$ is dense in $D$, the same holds on $D$ by continuity of
	each extended translation. This proves $\widehat\pi$-uniformity.

	Fix $x_0\in\widehat X$ and choose $y\in X$ with $(x_0,y)\in D$.
	Then $(x,y)\in D$ for $x$ near $x_0$. Shrink $U$ so that $(sy,s_0y)\in E$
	for $s\in U$. The chain $sx,sy,s_0y,s_0x_0$ gives $(sx,s_0x_0)\in E^3$,
	proving joint continuity. For the equiuniform case use Lemma~\ref{l:completion1}(2).

	See also \cite[Theorem~1.8]{Me-sing89} for groups and
	\cite[Corollary~2.5]{Me-FragmCont98} for the extension of a $\pi$-uniform map.
\end{proof}

\sk
The bounded case of the following lemma is due to J.~de Vries
(\emph{A note on compactifications of $G$-spaces}, ZW~61/75, Lemma~1).
For the quasibounded case see \cite{Me-diss85}.

\begin{lem} \label{l:saturation-qb}
	Let $\U$ be a compatible uniformity on a $G$-space $X$. For $g\in G$ and
	$P\in\U$ put $gP:=\{(gx,gy):(x,y)\in P\}$.
	The family $\{gP:g\in G,\ P\in\U\}$ is a subbase of a compatible saturated
	uniformity $\U_*\supseteq\U$. If $\U$ is quasibounded (bounded), so is $\U_*$.

\end{lem}
\begin{proof}
	By Lemma~\ref{l:noteasy}(1),(2) only quasiboundedness remains to be checked.
	Given $hP$ with $h\in G$ and $P\in\U$, choose $Q\in\U$ and $U\in N_e$ such
	that $uQ\subseteq P$ for every $u\in U$. Then $g(hQ)\subseteq hP$ whenever
	$g\in hUh^{-1}$. This proves quasiboundedness on a subbase and hence on $\U_*$.
\end{proof}

For $S=G$ the uniformity denoted by $\U^S$ in Lemma~\ref{l:noteasy} is $\U_*$.
Here we reserve $\U^G$ for the construction in the next lemma, so that
$\U^G\subseteq\U\subseteq\U_*$.

\begin{lem} \label{q-->b} \cite{Me-sing89,Me-diss85,Me-EqComp84} (see also \cite[Lemma~3.8]{Me-MaxEqComp})
	Let $X$ be a $G$-space with a topologically compatible uniformity $\U$.
	Assume that $\U$ is quasibounded. Then there exists a topologically compatible uniformity
	$\U^G \subseteq \U$ on $X$ such that $\U^G$ is bounded. Furthermore, if $\U$ is saturated then $\U^G $ is saturated, too (hence, $\U^G $ is an equiuniformity).
\end{lem}
\begin{proof}
	For every $U \in N_e$ and $\eps \in \U$ consider
	\begin{equation} \label{eq:Ueps}
	[U,\eps] :=\{(x,y) \in X\times X: \ \ \exists u_1, u_2 \in U \ \ \ (u_1x,u_2y) \in \eps \}.
	\end{equation}
	These sets are monotone in both arguments and contain $\eps$.
	Taking $U,\eps$ symmetric gives a filter base of symmetric sets.
	For a given $[U,\eps]$ choose a symmetric entourage $\eta$ with
	$\eta^2\subseteq\eps$. By quasiboundedness take a symmetric
	$V\in N_e(G)$ with $V^2\subseteq U$ and a symmetric entourage $\dl$
	such that $v\dl\subseteq\eta$ for all $v\in V$.
	If $(x,y),(y,z)\in[V,\dl]$, apply to each witnessing pair the inverse
	of its multiplier at $y$. We obtain $(ux,y),(y,wz)\in\eta$ for some
	$u,w\in V^2$. Hence $[V,\dl]^2\subseteq[U,\eps]$.

	The resulting uniformity $\U^G$ is coarser than $\U$. Given a nbd $O$
	of $x$, take a symmetric identity nbd $V$ and a nbd $W$ of $x$ with
	$VW\subseteq O$. Choose a symmetric $\dl\in\U$ with $\dl^2(x)\subseteq W$
	and shrink $V$ so that $Vx\subseteq\dl(x)$. Then $[V,\dl](x)\subseteq VW$,
	proving compatibility.

	Since $(x,ux)\in[U,\eps]$ for $u\in U$, boundedness follows from
	Exercise~\ref{exer:bound-e}. Finally, if $\U$ is saturated, so is $\U^G$
	by $g^{-1}[U,\eps]=[g^{-1}Ug,g^{-1}\eps]$.
\end{proof}

\sk
\begin{samepage}
\begin{thm} \cite{Me-diss85} \label{t:Tyc}
	Let $X$ be a Tychonoff %
	$G$-space.
	TFAE
	\ben
	\item $X$ is $G$-Tychonoff.
	\item $(X,\U) \in \mathrm{Unif}^G$ for some compatible uniform structure $\U$ on $X$.
	\item There exists a compatible uniform structure $\U$ on $X$ which is quasibounded.  %

	\een
\end{thm}
\end{samepage}
\begin{proof}
	$(1)\Rightarrow(2)$ follows from Theorem~\ref{t:flows}(7) and
	$\mathrm{EUnif}^G\subseteq\mathrm{Unif}^G$ (Lemma~\ref{l:BisQB}).
	$(2)\Rightarrow(3)$ is immediate.
	$(3)\Rightarrow(1)$ follows from Lemma~\ref{q-->b}, which gives a compatible
	bounded uniformity $\U^G$, and Theorem~\ref{t:flows}(6).
\end{proof}

\begin{cor} \label{c:LudVr} \emph{(Ludescher-de Vries \cite{Lud-Vr80})}
	Every continuous uniformly equicontinuous action of $G$ on a Hausdorff
	uniform space $(X,\U)$ makes $X$ $G$-Tychonoff. In particular, this holds
	if the $G$-space $X$ admits a compatible $G$-invariant metric.
\end{cor}

\begin{exer} \label{exer:greatest-EUnif-in}
	Let $(X,\U)\in\mathrm{Unif}^G$. Show that $\U^G$ is the greatest
	equiuniformity contained in $\U$.
	\emph{Hint.} If $\U_1\subseteq\U$ is bounded and $D\in\U_1$ is symmetric,
	then $[V,D]\subseteq D^3$ for some $V\in N_e$.
\end{exer}

\sk

Consider the following natural actions on $G$.
\begin{itemize}
	\item [(a)] \   $\a_l\colon  G \times G \to G, \ (g,x) \mapsto gx.$
	\item [(b)] \   $\a_r\colon  G \times G \to G, \ (g,x) \mapsto xg^{-1}.$
	\item [(c)] \   $\a_{\sharp}\colon  G \times G \to G, \ (g,x) \mapsto gxg^{-1}.$
	\item [(d)] \   $\a_{\diamond}\colon  (G\times G) \times G \to G, \ ((g_1,g_2),x) \mapsto g_1xg_2^{-1}.$
\end{itemize}

\sk
\begin{samepage}
\begin{exer} \label{exer:4-actions} For every Hausdorff topological group $G$ we have
	\begin{enumerate}
		\item $\lan (G,\U),\a_l \ran \in \mathrm{Unif}^G$ \ $\forall$ $\U \in \{\mathcal{R},\mathcal{L}, \mathcal{L \vee R}, \mathcal{L \wedge R}\}$ and \nl $\lan (G,\U),\a_l \ran \in \rm{EUnif}^G$ \ $\forall$ $\U \in \{\mathcal{R}, \mathcal{L \wedge R}\}$;
		\item $\lan (G,\U),\a_r \ran \in \mathrm{Unif}^G$ \ $\forall$ $\U \in \{\mathcal{R},\mathcal{L}, \mathcal{L \vee R}, \mathcal{L \wedge R}\}$ and \nl $\lan (G,\U),\a_r \ran \in \rm{EUnif}^G$ \ $\forall$ $\U \in \{\mathcal{L},  \mathcal{L \wedge R}\}$;
		\item $\lan (G,\U),\a_{\sharp} \ran \in \mathrm{Unif}^G$ \ $\forall$ $\U \in \{\mathcal{R},\mathcal{L}, \mathcal{L \vee R}, \mathcal{L \wedge R}\}$ and \nl
		$\lan (G,\mathcal{L \wedge R}),\a_{\sharp} \ran \in \rm{EUnif}^G$;
		\item  $\lan (G,\U),\a_{\diamond} \ran \in \mathrm{Unif}^{G \times G}$ \ $\forall$ $\U \in \{\mathcal{R},\mathcal{L}, \mathcal{L \vee R}, \mathcal{L \wedge R}\}$ and \nl
		$\lan (G,\mathcal{L \wedge R}),\a_{\diamond} \ran \in \rm{EUnif}^{G\times G}$.
	\end{enumerate}
\end{exer}
\end{samepage}

For the common proper compactification of these four actions see Lemma~\ref{l:diag}.

\sk
\subsection{An advantage of metrizable compactifications}

\begin{thm} \label{t:myBaire}
	\cite{Me-diss85}, \cite[Theorem~1.10]{Me-sing89}
	Let a Baire\index[t]{Baire space} topological group $G$ act on a metric space $(X,d)$ by uniformly
	continuous translations. Suppose that the orbit maps $\pi_y\colon G\to X$ are
	continuous for every $y$ in a dense subset $Y\subseteq X$. Then the action is
	jointly continuous, $(X,u(d))\in\mathrm{Unif}^G$ and $X$ is $G$-Tychonoff.
\end{thm}
\begin{proof}
	Fix $\eps>0$. For $n\geq 1$ let $M_n$ consist of all $g\in G$ such that
	\[
	d(ga,gb)\leq\eps\quad\text{whenever }a,b\in Y,\ d(a,b)<1/n.
	\]
	Each $M_n$ is closed by continuity of the orbit maps on $Y$.
	For fixed $g\in M_n$ the implication extends to $a,b\in X$ by density
	and continuity of the translation. Uniform continuity gives $G=\bigcup_n M_n$.
	By the Baire property, $Uh_0\subseteq M_n$ for some $n$, $h_0\in G$
	and $U\in N_e(G)$. Choose $\dl>0$ so that $d(a,b)<\dl$ implies
	$d(h_0^{-1}a,h_0^{-1}b)<1/n$. Applying the implication to $gh_0$
	gives $d(ga,gb)\leq\eps$ for every $g\in U$ if $d(a,b)<\dl$.
	Thus $u(d)$ is quasibounded. Apply Exercise~\ref{l:q-cont}
	and Theorem~\ref{t:Tyc}.
\end{proof}

Recall that $G_d$ denotes $G$ with the discrete topology.

\begin{thm} \label{t:MetrComp}
	\cite[Corollaries~1.11--1.12]{Me-sing89}
	Let $G$ be a Baire topological group. In both assertions separate continuity
	of the action on $X$ suffices.
	\begin{enumerate}
		\item If $(X,\rho)$ is a metric $G$-space and every $g$-translation is
		$\rho$-uniformly continuous, the extended action $G\times\bar X\to\bar X$
		on the metric completion is jointly continuous.
		\item Every metrizable $G_d$-compactification of a $G$-space $X$ is a $G$-compactification.
	\end{enumerate}
\end{thm}
\begin{proof}
	For (1) apply Theorems~\ref{t:myBaire} and~\ref{l:completion2}.
	For (2) apply Theorem~\ref{t:myBaire} to the compact metrizable target.
	Its translations are uniformly continuous, and by equivariance the orbit
	maps are continuous on the dense image of $X$.
\end{proof}

\begin{remark}\label{r:baire-hypotheses}
	Example~\ref{ex:Baire-essent} shows why the Baire hypothesis is needed in
	Theorems~\ref{t:myBaire} and~\ref{t:MetrComp}. For the metric on $\Q$ use
	the restriction of a compatible metric on the compactification in that example.
	For the metrizability hypothesis in Theorem~\ref{t:MetrComp}(2), take $G=\R$ in Example~\ref{ex:beta}.

\end{remark}

\sk
\subsection{Actions on groups by automorphisms}

\begin{defin}\label{d:uniform-linearization}
	Denote by $\mathrm{AUnif}^G$ and $\mathrm{LUnif}^G$ the classes of uniform
	$G$-spaces admitting an equivariant uniform embedding into a $G$-group
	and a Hausdorff locally convex linear $G$-space, respectively.
	In each case the ambient group carries its two-sided uniformity $\U_{L\vee R}$.
\end{defin}

\begin{prop} \label{p:allUnqb}
Let $X$ be a $G$-group.
Then $$(X,\U)\in\mathrm{Unif}^G\quad\text{for every }\U\in\{\U_R,\U_L,\U_{L\vee R},\U_{L\wedge R}\}.$$
\end{prop}
\begin{proof}

	Fix $g_0\in G$ and $V\in N_e(X)$. By joint continuity at $(g_0,e)$ there are
	$W\in N_e(X)$ and $U\in N_{g_0}(G)$ such that $g(W)\subseteq V$ for $g\in U$.
	Since $g$ is an automorphism, $g(WxW)\subseteq Vg(x)V$ for $x\in X$ and $g\in U$.
	This proves the assertion for $\U_{L\wedge R}$. Using $Wx$, $xW$ and
	$Wx\cap xW$ gives the cases $\U_R$, $\U_L$ and $\U_{L\vee R}$, respectively.
\end{proof}

\begin{cor}\label{c:uniform-inclusions}
\label{t:AutTych}$\mathrm{LUnif}^G\subseteq\mathrm{AUnif}^G\subseteq\mathrm{Unif}^G$. %
\end{cor}
\begin{proof}
	For the first inclusion use the additive group of the linear space. For the
	second apply Proposition~\ref{p:allUnqb} to $\U_{L\vee R}$ and pass to $G$-subspaces.
\end{proof}

This gives another proof of $ATych^G\subseteq Tych^G$
(Corollary~\ref{c:aut}). Indeed, the two-sided uniformity of the
ambient $G$-group induces a compatible uniformity on $X$ for which
the action is uniform. Apply Theorem~\ref{t:Tyc}.

\sk
\subsection{More properties of uniform $G$-spaces}

\sk
\begin{lem} \label{l:Sigma}
	Let $\pi\colon G\times X\to X$ be a continuous action and let
	$\Sigma=\{d_i\}_{i\in I}$ be a family of bounded pseudometrics generating
	a compatible uniformity $\U$ on $X$. Let $M$ be a nonempty family of nonempty
	subsets of $G$. For $A\in M$ and $i\in I$ put
	$$d_{A,i}(x,y):=\sup_{g\in A}d_i(gx,gy).$$
	Denote by $\xi=\xi(\Sigma,M)$ the uniformity generated by
	$\Sigma_M=\{d_{A,i}:A\in M,\ i\in I\}$.

	\ben
	\item If every $A \in M$ acts equicontinuously on $(X,\U)$ then $\operatorname{top}(\xi)=\operatorname{top}(\U)$.
	\item If for every $A \in M$ there exist $V \in N_e$ and $B \in M$ such that $AV \subseteq B$ then the action is $\xi$-quasibounded.
	\item If there exists $A \in M$ such that $e \in A$ then $\U \subseteq \xi$.
	\een
\end{lem}
\begin{proof}
	(1) Equicontinuity makes each $d_{A,i}$ continuous. Conversely, fix $g\in A\in M$.
	The pseudometrics $(x,y)\mapsto d_i(gx,gy)$ generate the original topology
	since $g$ is a homeomorphism, and $d_i(gx,gy)\leq d_{A,i}(x,y)$.

	(2) If $AV\subseteq B$, then for $v\in V$
	$$d_{A,i}(vx,vy)=\sup_{g\in A}d_i(gvx,gvy)\leq d_{B,i}(x,y).$$
	This gives quasiboundedness on a subbase of $\xi$.

	(3) If $e\in A$, then $d_i\leq d_{A,i}$ for every $i\in I$.
\end{proof}

\begin{exer} \label{exer:K-equic} \
	\ben
	\item If the action $\pi\colon  G \times X \to X$ is continuous then every compact subset $K \subseteq G$ acts $\U$-equicontinuously for every topologically compatible uniformity $\U$ on $X$.
	\item If, in addition, $(X,\U) \in \mathrm{Unif}^G$ then every compact subset $K \subseteq G$ acts $\U$-uniformly equicontinuously.
	\item For a continuous action of a locally compact group $G$ on a Hausdorff
	uniform space $(X,\U)$ the following are equivalent.
	\begin{enumerate}
		\item $(X,\U)\in\mathrm{Unif}^G$.
		\item Every compact subset $K \subseteq G$ acts $\U$-uniformly equicontinuously.
	\end{enumerate}
	\een
\end{exer}

\begin{thm} \label{l:U} (de Vries \cite{Vr-LinComp82}, \cite[Corollary~4.6]{Vr-Revis00}, see also \cite{Me-diss85})
	Let $G\times X\to X$ be a continuous action on a Tychonoff space $X$.
	Suppose that a neighborhood $U$ of $e$
	acts equicontinuously on $X$ with respect to some compatible uniformity $\U$. Then
	$X$ is $G$-Tychonoff.
\end{thm}
\begin{proof}
	Choose symmetric identity neighborhoods $U_n$ such that $U_1^2\subseteq U$
	and $U_{n+1}^2\subseteq U_n$ for $n\geq 1$. Put $V_n=U_1\cdots U_n$.
	Successively combining the factors from the right gives $V_n\subseteq U_1^2\subseteq U$.
	Thus each $V_n$ acts equicontinuously. Also $e\in V_n$ and $V_nU_{n+1}=V_{n+1}$.

	Take a family $\Sigma$ of bounded pseudometrics generating $\U$ and put
	$M=\{V_n:n\geq 1\}$. By Lemma~\ref{l:Sigma}, $\xi(\Sigma,M)\supseteq\U$
	is compatible and quasibounded. Now apply Theorem~\ref{t:Tyc}.
\end{proof}

For every Tychonoff space $X$ there exists the greatest compatible uniformity on $X$. We denote it
by $\U_{max}$. \index[s]{$\U_{max}$}

\begin{thm} \label{c:LCqB} \cite{Me-diss85}
	Let $G$ be locally compact and let $X$ be a Tychonoff $G$-space.
	Then $(X,\U_{max})\in\mathrm{Unif}^G$.
	Moreover, every compact subset $K \subset G$ acts uniformly equicontinuously
	on $(X, \U_{max})$.
\end{thm}
\begin{proof}
	By Exercise~\ref{exer:K-equic}(1) a compact identity neighborhood acts
	equicontinuously for $\U_{max}$. The proof of Theorem~\ref{l:U} yields
	a compatible quasibounded uniformity $\xi\supseteq\U_{max}$. By maximality
	$\xi=\U_{max}$. Every homeomorphism of $X$ preserves $\U_{max}$, so it is
	saturated. The last assertion follows from Exercise~\ref{exer:K-equic}(2).
\end{proof}

\sk

\begin{thm} \label{t:G-proxOfQuasib} \cite[Theorem~4.1]{Me-MaxEqComp}
	Let $(X,\U)\in\mathrm{Unif}^G$. Then the rule
	\begin{equation} \label{eq:GproximityFrom}
		A \ \nu \ B \Leftrightarrow \forall V \in N_e \ \ \ VA \ \delta_{\U} \ VB
	\end{equation}
	defines the $G$-proximity $\nu=\delta_{\U^G}$ corresponding to the greatest
	\textbf{$\U$-uniform} $G$-compactification of $X$. That is, $\rho\preceq\nu$
	for every $G$-proximity $\rho\preceq\delta_{\U}$.
\end{thm}
\begin{proof}
	By \eqref{eq:Ueps}, for $V\in N_e$ and $\eps\in\U$,
	$$[V,\eps]\cap(A\times B)=\emptyset
	\quad\Longleftrightarrow\quad \eps\cap(VA\times VB)=\emptyset.$$
	Since the $[V,\eps]$ form a base of $\U^G$, \eqref{eq:GproximityFrom}
	gives $\nu=\delta_{\U^G}$. This is a $G$-proximity by
	Lemma~\ref{q-->b} and Proposition~\ref{equiun->S-prox}.
	Also $\nu\preceq\delta_{\U}$ since $\U^G\subseteq\U$.

	Let $\rho\preceq\delta_{\U}$ be a $G$-proximity and let $A\ \overline{\rho}\ B$.
	By Definition~\ref{S-proxi} there is a symmetric $V\in N_e$ such that
	$VA\ \overline{\rho}\ VB$. Thus $VA\ \overline{\delta_{\U}}\ VB$, whence
	$A\ \overline{\nu}\ B$ by \eqref{eq:GproximityFrom}. This proves $\rho\preceq\nu$.
	For the compactification correspondence see Theorem~\ref{S:Smirnov}.
\end{proof}

\begin{cor} \label{c:aut2}
	Let $G$ act continuously by automorphisms on a topological group $X$.
	Write $UA:=\bigcup_{g\in U}g(A)$ for $U\subseteq G$ and $A\subseteq X$.
	Then the rule
	$$A\ \rem\ B\ \Longleftrightarrow\
	\exists V\in N_e(X)\ \exists U\in N_e(G)\quad V(UA)\cap V(UB)=\emptyset$$
	defines the $G$-proximity corresponding to the greatest $\mathcal{R}(X)$-uniform
	$G$-compactification of $X$, where $\mathcal{R}(X)$ is the right uniformity of $X$.
\end{cor}
\begin{proof}
	By Proposition~\ref{p:allUnqb}, $(X,\mathcal{R}(X))\in\mathrm{Unif}^G$.
	Subsets $C,D$ of $X$ are $\mathcal{R}(X)$-far iff $VC\cap VD=\emptyset$
	for some $V\in N_e(X)$. Now apply Theorem~\ref{t:G-proxOfQuasib}.
\end{proof}

\begin{prop} \label{p:metr_prox}
	Let $(X,d)$ be a metric $G$-space with $(X,\U(d))\in\mathrm{Unif}^G$
	(e.g., $d$ is $G$-invariant). Then the rule
	$$
	A \ \rem \ B \Leftrightarrow \exists V \in N_e \ \ d(VA,VB) > 0
	$$
	defines the $G$-proximity corresponding to the greatest \textbf{$d$-uniform}
	$G$-compactification of $X$.

\end{prop}
\begin{proof}
	The proximity of $\U(d)$ is given by $A\ \dl_d\ B$ iff $d(A,B)=0$, where
	$d(A,B):=\inf\{d(a,b):a\in A,\ b\in B\}$ and $\inf\emptyset=+\infty$.
	Apply Theorem~\ref{t:G-proxOfQuasib}.
\end{proof}

By Theorem~\ref{t:myBaire}, Proposition~\ref{p:metr_prox} applies whenever
$G$ is Baire, the translations are $d$-uniformly continuous and the orbit maps
of points in a dense subset of $X$ are continuous.

\sk
\sk
\begin{thm} \label{t:UrysGreatestComp}\label{r:Urys}
	Let $X$ be the Urysohn sphere $\mathbb{U}_1$ or the Urysohn space
	$\mathbb{U}$, with metric $d$, and let $G=\Is(X)$ carry the pointwise
	topology. Then for all $A,B\subseteq X$,
	\[
	A\ \overline{\beta_G}\ B\quad\Longleftrightarrow\quad
	\exists U\in N_e(G)\quad d(UA,UB)>0.
	\]
\end{thm}
\begin{proof}
	For the sphere see \cite[Theorem~4.6]{Me-MaxEqComp}.
	In both cases $\beta_G X\simeq\g X$ by Theorems~\ref{t:Urys}
	and~\ref{t:Urys_1} (joint work with T.~Ibarluc\'ia,
	\cite[Theorems~3.6 and~3.7]{IbMe20}).
	Since $\U_{w,d}\subseteq\U(d)$, the map $X\to\g X$ is $d$-uniformly
	continuous by Definition~\ref{d:Gr-comp}. Apply Proposition~\ref{p:metr_prox}.
\end{proof}

\sk
We use the conventions of \cite[Section~4]{IbMe20} for separably categorical metric structures.

\begin{thm} \label{t:Tomas} \cite[Remark~4.7]{Me-MaxEqComp}
	\emph{(Maximal $G$-compactification for $\aleph_0$-categorical metric structures)}
	\nt Let $(M,d)$ be an $\aleph_0$-categorical metric structure and let
	$G:=\Aut(M)$ have the pointwise topology. For all subsets $A,B$ of $M$,
	$$
	A \ \overline{\beta_G} \ B \Leftrightarrow \exists V \in N_e  \ \ \
	d(VA,VB) > 0.
	$$
\end{thm}
\begin{proof}
	By \cite[Proposition~4.2]{IbMe20}, every $f\in\RUC_G(M)$ is
	$d$-uniformly continuous. Since the continuous real functions on a compact
	space generate its uniformity, every $G$-compactification of $M$ is $d$-uniform.
	Now apply Proposition~\ref{p:metr_prox} to the isometric action on $(M,d)$.
\end{proof}

By \cite[Theorem~4.4]{IbMe20}, $\beta_G M$ can be identified with the space $S_1(M)$ of \textit{1-types} over $M$.

\begin{cor} \cite{Me-diss85} and \cite[Theorem~4.8]{Me-MaxEqComp}  \label{c:MaxGproximityLocCompG} (Maximal $G$-proximity for locally compact $G$)

	Let $G$ be a locally compact group and $X$ a Tychonoff $G$-space.
	Then the maximal $G$-proximity $\beta_G$ is given in terms of the
	maximal topological proximity $\beta$ by
	$$
	A \ \beta_G \ B \Longleftrightarrow UA \ \beta \ UB \ \ \ \forall U \in N_e(G).
	$$
	If $X$ is normal, then
	$$
	A\ \beta_G\ B\ \Longleftrightarrow\ U\overline A\cap U\overline B\ne\emptyset
	\quad\forall U\in N_e(G).
	$$
\end{cor}
\begin{proof}
	Every bounded continuous real function on $X$ is $\U_{max}$-uniformly continuous.
	Hence $\dl_{\U_{max}}=\beta$ and every compactification of $X$ is
	$\U_{max}$-uniform. Theorems~\ref{c:LCqB} and~\ref{t:G-proxOfQuasib}
	now give the first formula.

	The relation $UA\ \beta\ UB$ means that $UA$ and $UB$ cannot be functionally
	separated. For normal $X$ this means that their closures meet. In both
	formulas it suffices to take $U$ from a base of compact identity neighborhoods.
	For such $U$, $\overline{UA}=U\overline A$ and $\overline{UB}=U\overline B$
	(see the proof of Theorem~\ref{t:lc-norm}(1)).
\end{proof}

\begin{remark}\label{r:necessity-loccompact}
	Local compactness of $G$ is essential in Corollary~\ref{c:MaxGproximityLocCompG}.
	For any non-locally compact Polish group $G$, take the sum $S=\bigoplus_U X_U$ with the action $\a^*$
	from the proof of Theorem~\ref{t:mainMeScarr} (Megrelishvili and Scarr
	\cite[proof of Theorem~4.3]{MeSc98}), using a countable base at $e$.
	For the hypotheses on $G$ see the proof of Corollary~\ref{t:PolishV}.
	Each $X_U$ is open in a compact metrizable space. Thus $S$ is second countable,
	metrizable and locally compact, hence $G$-Tychonoff by Theorem~\ref{t:LocCom-G}.
	The closed disjoint invariant subsets $C,D$ of $S$ constructed there are
	$\beta$-far. As proved there, no function in $C_{\a^*}(S)$ separates
	them, so $C\ \beta_G\ D$. Yet $UC=C$ and $UD=D$ for every $U\in N_e(G)$.
\end{remark}

\begin{remark} \label{r:smirnov-filters} (Description of $\beta_G X$ by filters)
	The points of the \textit{Smirnov compactification} $s_\delta\colon X\to sX$
	of a proximity space $(X,\delta)$ are the $\delta$-\textit{ends}, i.e., the
	maximal centered $\delta$-systems. See \cite{Smirnov52} and Yu.~M.~Smirnov,
	\emph{On proximity spaces}, Mat.\ Sb.\ \textbf{31(73)} (1952), 543--574.
	A family $\xi$ is a $\delta$-\textit{system} if for every $A\in\xi$ there is
	$B\in\xi$ with $B\Subset A$, i.e., $B$ and $A^c:=X\setminus A$ are $\delta$-far.
For $\delta=\beta_G$ and $X$ Tychonoff, if $G$ is locally compact,
$B\Subset A$ iff $VB$ and $VA^c$ are functionally separated for some
$V\in N_e(G)$ (Corollary~\ref{c:MaxGproximityLocCompG}).

The same criterion holds for arbitrary $G$ if $X$ is Hausdorff and
$G$-normal~\cite{Me-EqNorm83}. Indeed, functional separation gives
$V\overline B\cap V\overline{A^c}=\emptyset$, so apply
Corollary~\ref{c:ForGnormal}. The converse follows from
Definition~\ref{S-proxi} at $e$ and $\beta_G\preceq\beta$.

For an $\aleph_0$-categorical metric structure $(M,d)$ and $G=\Aut(M)$,
Theorem~\ref{t:Tomas} gives $B\Subset A$ iff $d(VB,VA^c)>0$
for some $V\in N_e(G)$.
\end{remark}

\sk
\subsection{Some maximal $G$-compactifications}

\sk \sk
\subsection*{Massive actions}

\begin{defin} \label{d:G-cof}
	Let $(X,\U)\in\mathrm{Unif}^G$. The action is $\U$-\textit{massive}
	if the uniformity $\U^G$ of Lemma~\ref{q-->b} is totally bounded.
\end{defin}

\begin{prop} \label{p:massive} \cite[Proposition~5.3]{Me-MaxEqComp}
	Let $(X,\U)\in\mathrm{Unif}^G$. Consider the following conditions.
	\begin{enumerate}
		\item The greatest $\U$-uniform $G$-compactification of $X$ is metrizable.
		\item The action is $\U$-massive.
	\end{enumerate}
	Then $(1)\Rightarrow(2)$. If $G$ and $\U$ are metrizable, then also $(2)\Rightarrow(1)$.
\end{prop}
\begin{proof}
	By Theorem~\ref{t:G-proxOfQuasib} the compactification in (1) is the Samuel
	compactification $sX$ of $(X,\U^G)$.

	$(1)\Rightarrow(2)$. If $\U^G$ is not totally bounded, there is an infinite
	$\U^G$-uniformly discrete set in $X$. Any two disjoint subsets of this set
	are $\delta_{\U^G}$-far and hence have disjoint closures in $sX$. Thus no
	sequence of distinct points of the set has a convergent subsequence in $sX$,
	contrary to (1).

	$(2)\Rightarrow(1)$. If $G$ and $\U$ are metrizable, \eqref{eq:Ueps} gives
	a countable base for $\U^G$. By (2), its completion is compact metrizable
	and coincides with $sX$.
\end{proof}

Let $G$ act continuously on a discrete space $X$. We call the action
\textit{strongly $G$-massive} if for every finite $F\subseteq X$ the pointwise
stabilizer $St_F:=\{g\in G:gx=x\ \forall x\in F\}$ has finitely many orbits on $X$.

Suppose that the subgroups $St_F$ form a neighborhood base at $e$, as they do
for $G\leq S(X)$ with the topology of pointwise convergence. Then the action
is strongly $G$-massive iff it is $\U_{discr}$-massive. Indeed, by
\eqref{eq:Ueps} the entourages $[St_F,\Delta_X]$ form a base of $\U_{discr}^G$
and $[St_F,\Delta_X](x)=St_F x$. Thus a finite cover by balls for each such
entourage amounts to finiteness of the corresponding orbit space.
Since every map from $(X,\U_{discr})$ to a uniform space is uniformly continuous,
the compactification in Proposition~\ref{p:massive}(1) is $\beta_G X$.

For $G\leq S(X)$ with the permutation topology, B.V.~Sorin
\cite[Theorem~3.1]{SorinOlig25} proved that the maximal equiuniformity
on the discrete space $X$ is totally bounded iff the action is
\emph{oligomorphic}\index[t]{oligomorphic action}, i.e., the diagonal
action on $X^n$ has only finitely many orbits for every $n\geq 1$.

\begin{example}\label{ex:discrete-orders}
	We give examples of strongly $G$-massive actions \cite[Examples~5.4]{Me-MaxEqComp}.
	In each case $X$ is discrete and the groups carry the topology of pointwise
	convergence on $X$.
	\begin{enumerate}
		\item For the natural action of $G=S_\infty$ on $X=\N$, the $St_F$-orbits
		are the singletons in $F$ and $\N\setminus F$. Here $\beta_G X$ is the
		Alexandrov compactification $\N\cup\{\infty\}$ (see Example~\ref{ex:symmetric-alex}).

		\item Let $X=(\Q,\leq)$ and $G=\Aut(\Q,\leq)$. For $F=\{t_1<\cdots<t_m\}$
		the $St_F$-orbits are the singletons in $F$ and the $m+1$ complementary
		intervals. Hence $\beta_G X$ is metrizable by Proposition~\ref{p:massive}.
		The completion of $(X,\U_{discr}^G)$ is the inverse limit of these finite
		linearly ordered orbit spaces. Thus $X\to\beta_G X$ is a proper
		$G$-compactification and $\beta_G X$ is a linearly ordered $G$-space.

		Every dense subgroup has the same orbit partitions, since prescribing
		finitely many images defines an open condition. One example is Thompson's
		group $F$ acting on the dyadic rationals of $(0,1)$, identified with $\Q$
		by an order isomorphism.

		\item The circular analogue of (2) holds for $X=(\Q/\Z,\circ)$,
		$G=\Aut(\Q/\Z,\circ)$ and its dense subgroups. For Thompson's group $T$
		identify the dyadic points of the circle with $\Q/\Z$ by a circular order
		isomorphism. In each case $\beta_G X\setminus X$ is the \textit{universal
		minimal $G$-space} $M(G)$, by Theorem~\ref{thm;ep}(1)
		(Glasner and Megrelishvili \cite[Theorem~4.9, arXiv v4]{GM-UltraHom19}).
		See Chapter~\ref{s:GenAmenTam}.
	\end{enumerate}
\end{example}

\sk
\section{Non-archimedean groups and uniformities} \label{s:na-uniformities}

\subsection{NA uniformities} \label{s:na-uniform-spaces}

A.F.~Monna~\cite[Definition~4, p.~481]{Monna50} introduced the notion of
{\it non-archimedean}\index[t]{non-archimedean} uniform spaces.
A uniform space $(X,\U)$ is non-archimedean if it has a base $\mathcal{B}$ consisting of equivalence relations
(or, partitions, in the language of coverings)
on $X$. Equivalently, the large uniform dimension $\dim\U$ is zero.
For example, $\Q$ has covering dimension zero, but its usual metric uniformity is not NA. Indeed, any two rationals can be joined by a finite chain with steps smaller than a given $\varepsilon>0$.

A \emph{Stone space} is  a compact zero-dimensional space.  It is
easy to see that such a space is always non-archimedean. %
There exist $2^{\aleph_0}$ pairwise nonhomeomorphic metrizable Stone spaces
(see, for example, \cite[p.~493]{CamerloGao01}).

A metric space $(X,d)$ is  an \emph{ultra-metric space}
if $d$ is an \emph{ultra-metric}, i.e., it satisfies {\it the strong
	triangle inequality}
$d(x,z) \leq \max \{d(x,y), d(y,z)\}$.

Allowing the distance between distinct elements to be zero we obtain
the definition of  an \emph{ultra-pseudometric}.
For every ultra-pseudometric $d$ on $X$ %
the open balls of radius $\varepsilon >0$ form a clopen partition of
$X.$ So, the uniformity induced by any ultra-pseudometric $d$ on $X$
is non-archimedean. A uniformity is non-archimedean if and only if
it is generated by a system $\{d_i\}_{i \in I}$ of {\it
	ultra-pseudometrics}.

\begin{exer}
	\label{unifp}
	Let $(X,\mu)$ be a non-archimedean uniform space. Then the totally bounded replica
	$(X,\mu_{fin})$
	and the uniform completion $(\bar{X},\bar{\mu})$ of $(X,\mu)$ both
	are non-archimedean uniform spaces.
\end{exer}
\noindent\emph{Hint.} Refine a finite uniform cover by a uniform partition and group its cells
according to a containing cover member. For the completion, use the closure of the image
of $X$ in the product of the discrete quotients by its basic equivalence relations.
See also our joint work with M.~Shlossberg~\cite[Lemma~3.1]{MS1}.

For infinite cardinals $\lambda,\kappa$, give $\kappa^\lambda$ the product uniformity
of $\lambda$ copies of the discrete uniform space $\kappa$. Denote by
$\mathbf{Unif}_{\sna}(\lambda,\kappa)$ the class of Hausdorff NA uniform spaces
$(X,\U)$ such that $w(\U)\leq\lambda$ and $l(\U)\leq\kappa$.

\begin{lem} \label{l:UnLindNA} \cite[Lemma~2.4]{MeSh-FrNA13}
	\ben
	\item The Baire space $B(\kappa)=\kappa^{\aleph_0}$ is a universal uniform space in the class $\mathbf{Unif}_{\sna}(\aleph_0,\kappa)$ of all metrizable
	non-archimedean uniform spaces $(X,{\mathcal U})$ such that $l({\mathcal U}) \leq \kappa$.
	\item The generalized Baire space $\kappa^{\lambda}$ is a universal uniform space in $\mathbf{Unif}_{\sna}(\lambda,\kappa)$.
	\een

\end{lem}
\begin{proof}
Choose a base $\mathcal E$ of equivalence entourages with $|\mathcal E|\leq\lambda$.
For every $E\in\mathcal E$, an $E$-dense set meets every class, so $|X/E|\leq\kappa$.
The diagonal of the quotient maps embeds $X$ uniformly into $\prod_{E\in\mathcal E}X/E$
and hence into $\kappa^\lambda$. The product itself belongs to the stated class, since a basic entourage specifies agreement in finitely many coordinates and has at most
$\kappa$ classes. This proves (2), and (1) is the case $\lambda=\aleph_0$.
\end{proof}

R.~L.~Ellis \cite{Ellis} proved that every uniformly continuous ultra-pseudometric on
a subspace of an NA uniform space extends to a uniformly continuous ultra-pseudometric
on the whole space. His uniform retraction theorem gives the following proof.

\begin{lem} \label{l:BaireCoUniv} \cite[Lemma~6.2]{MeSh-FrNA13}
For every infinite cardinal $\kappa$, the Baire space $B(\kappa)$ is co-universal
in the class of nonempty complete metrizable NA uniform spaces $(X,\U)$ of topological weight
$w(X)\leq\kappa$.
\end{lem}

\begin{proof}
Since $l(\U)\leq w(X)\leq\kappa$, Lemma~\ref{l:UnLindNA}(1) gives a uniform
embedding $i\colon X\hookrightarrow B(\kappa)$. Its image is complete for the
induced uniformity and hence closed. By Ellis's theorem \cite{Ellis}, there is
a uniformly continuous retraction $r\colon B(\kappa)\to i(X)$. Then $i^{-1}r$
is a uniformly continuous surjection with uniformly continuous section $i$, hence a quotient map.
\end{proof}

Alternatively, apply the open mapping result of D.~Shakhmatov,
J.~Pelant and S.~Watson~\cite{SPW95} to a bounded complete metric
generating $\U$. It gives a uniformly continuous open surjection
$B(\kappa)\to X$.

Completeness cannot be dropped from this assertion. For $\kappa=\aleph_0$ there
are at most $2^{\aleph_0}$ continuous maps $\N^{\N}\to 2^{\N}$, since each is determined
on a countable dense set. The Cantor set has $2^{2^{\aleph_0}}$ subsets. With the
inherited uniformity each belongs to $\mathbf{Unif}_{\sna}(\aleph_0,\aleph_0)$,
but some nonempty subset is the image of no such map.

\sk
\subsection{NA groups} \label{s:na-groups}

Throughout this subsection the topological groups are Hausdorff.
A topological group $G$ is said to be {\it non-archimedean} if it
has a local base $B$ at the identity consisting of open subgroups.
Notation: $G \in \mathcal{NA}$.
If in this definition every $H \in B$ is a normal subgroup of $G$ then we obtain the subclass of all \emph{balanced} (or, $SIN$) non-archimedean groups.
Notation: $G \in \mathcal{NA}_b$.
All prodiscrete (in particular, profinite) groups are in $\mathcal{NA}_b$.

The study of non-archimedean groups and non-archimedean uniformities  has great influence on
various fields of Mathematics: Functional Analysis,
Descriptive Set Theory and Computer Science are only some of them.

All $\mathcal{NA}$ groups are totally disconnected. For every locally compact totally
disconnected group $G$, both $G$ and $\Aut(G)$, the latter with the Birkhoff topology,
are $\mathcal{NA}$ \cite[Theorems~7.7 and 26.8]{HR}. Every abelian $\mathcal{NA}$
group embeds in the product of the discrete groups $G/H$ over a base of open subgroups $H$.

By Teleman's results~\cite{Te}, every topological group embeds in
$\Homeo(X)$ for some compact space $X$ and in the group $\Is(M,d)$
of isometries of some metric space $(M,d)$ with the pointwise topology.
Similar characterizations are true for
$\mathcal{NA}$ with compact zero-dimensional spaces $X$ and
ultra-metric spaces $(M,d)$ \cite[Lemma~3.2 and Theorem~5.1]{MS1}.

\begin{lem} \label{l:stone-homeo}
	For a Stone space $X$, the group $H(X)=\Homeo(X)$ with the compact-open topology
	is non-archimedean and $w(H(X))\leq w(X)$.
\end{lem}
\begin{proof}
	For each finite clopen partition $P$ of $X$ put
	\[
	M(P)=\{g\in H(X):gA=A\ \text{for every }A\in P\}.
	\]
	These open subgroups form a local base. Indeed, if $K$ is compact
	and $K\subseteq U$ with $U$ open, choose a clopen $A$ with
	$K\subseteq A\subseteq U$. Stabilizing $A$ ensures $gK\subseteq U$.
	Thus two-element partitions give a local subbase.
	The action on the discrete set $B$ of clopen subsets of $X$ embeds
	$H(X)$ in the pointwise permutation group of $B$, since clopen sets
	separate points. By compactness every clopen set is a finite union
	of members of a fixed base. Hence $|B|\leq w(X)$ and $w(H(X))\leq w(X)$.
\end{proof}

More generally, for every Hausdorff non-archimedean uniform space $(X,\U)$
consider the group $\rm{Unif}(X,\U)$ of all uniform automorphisms of $X$
(that is, the bijective functions $f\colon  X \to X$ such that both $f$
and $f^{-1}$ are $\U$-uniform). Then $\rm{Unif}(X,\U)$ is a
non-archimedean topological group
in the topology induced by the uniformity of uniform convergence.

\begin{lem} \label{l:firstpart}
	For a Hausdorff topological group $G$ the following assertions are equivalent.
	\ben
	\item $G$ is a non-archimedean topological group.
	\item The right (left) uniformity on $G$ is non-archimedean.
	\item $\dim \beta_G G =0$, where $\beta_G G$ is the maximal $G$-compactification of $G$.
	\item $G$ is a topological subgroup of $\Homeo(X)$ for some Stone
	space $X$ (where $w(X)=w(G)$).
	\item
	$G$ is a topological subgroup of $\rm{Unif}(Y,\U)$ for some
	non-archimedean uniformity $\U$ on %
	$Y$.
	\een
\end{lem}
\begin{proof}
	The equivalence of (1) and (3) is due to V.~Pestov \cite[Proposition~3.4]{Pest-old}.
	For (1), (3) and (4) see our joint work with T.~Scarr~\cite[Theorem~3.3]{MeSc01}.
	For all five assertions see Megrelishvili and M.~Shlossberg~\cite[Lemma~3.2]{MS1}.

	(1) $\Rightarrow$ (2) Let $\{H_i\}_{i \in I}$ be a local base at
	$e$ (the neutral element of $G$), where each $H_i$ is an open (hence, clopen) subgroup of %
	$G.$
	Then the corresponding decomposition of %
	$G=\cup_{g \in G} H_ig$ by right $H_i$-cosets defines an equivalence relation
	$\Omega_i$ and the set %
	$\{\Omega_i\}_{i \in I}$ is a
	base of the right uniform structure $\U_R$ on $G$.

	(2) $\Rightarrow$ (3) By Exercise~\ref{unifp}, the completion of
	$(G,(\U_R)_{fin})$ is NA. This is the Samuel compactification of $(G,\U_R)$,
	that is, the greatest compactification $\beta_G G$ of the left translation
	action (Theorem~\ref{t:G/H}). Hence $\dim\beta_G G=0$.

	(3) $\Rightarrow$ (4) By Theorem~\ref{t:G-Sklyarenko}(2), the left action
	of $G$ on itself has a zero-dimensional proper $G$-compactification
	$j\colon G\hookrightarrow X$ with $w(X)\leq w(G)\cdot l^u(G)=w(G)$.
	The embedding $j$ gives the reverse inequality. Joint continuity of the action
	on compact $X$ gives a continuous homomorphism $\varphi\colon G\to\Homeo(X)$.
	Evaluation at $j(e)$ recovers $j(g)=\varphi(g)j(e)$, so $\varphi$ is a topological embedding.

	(4) $\Rightarrow$ (5) Use the unique compatible uniformity on $X$.
	Uniform convergence on $H(X)$ gives the compact-open topology.

	(5) $\Rightarrow$ (1) The non-archimedean uniformity $\U$ has a
	base $\mathfrak{B}$ where each $P \in \mathfrak{B}$ is an
	equivalence relation. Then the subsets
	$M(P):=\{g\in G:\ (gy,y)\in P \ \forall y\in Y\}$
	form a local base of $G$. Observe that $M(P)$ is a subgroup of $G$.
\end{proof}

There is also a direct proof of (3) $\Rightarrow$ (1).
Given $U\in N_e(G)$, take a clopen nbd $A$ of $e$ in $\beta_G G$
with $A\cap G\subseteq U$. Its setwise stabilizer is open by
Lemma~\ref{l:stone-homeo} and continuity of $G\to H(\beta_G G)$.
It is contained in $U$, since $gA=A$ implies $g=ge\in A\cap G$.

\begin{exer} \label{ex:na-coset}
	Let $G$ be an NA group and $H$ a subgroup. Then the standard right uniformity
	on $G/H$ (Example~\ref{e:gr-unif}) is NA. It is separated precisely when $H$ is closed.
\end{exer}
\noindent\emph{Hint.} For each basic open subgroup $V\leq G$, the classes of the
corresponding entourage are the $V$-orbits $VgH/H$.

\sk
\subsection{The equivariant universality and couniversality of the Cantor cube} \label{s:na-Cantor}

For a Hausdorff non-archimedean group $G$ take a base $\mathcal H$
of open subgroups at $e$, of size at most $w(G)$. The action on the
discrete sum $\Omega=\bigsqcup_{H\in\mathcal H}G/H$ embeds $G$ in
the pointwise permutation group $S(\Omega)$. Indeed, the point
stabilizers are open and those of the distinguished cosets $eH$
recover the given base. Each $G/H$ has cardinality at most $w(G)$
since its cosets are disjoint open sets. We may add fixed points to
make $|\Omega|=w(G)$.

Coordinate permutations give a topological embedding
$S(\Omega)\hookrightarrow H(2^\Omega)$. The action is jointly
continuous, and the setwise stabilizer of the clopen cylinder
$\{x:x(\omega)=1\}$ recovers the stabilizer of $\omega$.
This also gives a direct proof of (1) $\Rightarrow$ (4) in
Lemma~\ref{l:firstpart}.

\begin{thm} \label{t:Eq-Cantor} \cite[Theorem~3.5]{MeSc01}
	Let $G$ be a non-archimedean separable metrizable group acting jointly continuously
	on a nonempty compact metrizable zero-dimensional space $X$. Let $C=2^{\N}$. Then
	\begin{enumerate}
		\item there exists a topological group embedding $\varphi\colon  G \hookrightarrow H(C)$;
		\item there exists a topological embedding $\psi\colon X\hookrightarrow C$
		equivariant with respect to $\varphi$, such that $\psi(X)$ is a $\varphi(G)$-equivariant retract of $C$.
	\end{enumerate}
\end{thm}
\begin{proof}
	Choose $\Omega$ countably infinite as above and put $Y=2^\Omega$.
	The action of $G$ on $Y$ fixes the zero vector and realizes $G$
	as a topological subgroup of $H(Y)$. The compact metrizable
	zero-dimensional space $X\times Y$ has no isolated points, so it is
	homeomorphic to $C$ by Brouwer's theorem. Use the diagonal action on
	$X\times Y$. Joint continuity gives a continuous homomorphism
	$\varphi\colon G\to H(X\times Y)$. Restriction to a slice
	$\{x_*\}\times Y$ followed by projection onto $Y$ recovers the given
	embedding in $H(Y)$ continuously. Hence $\varphi$ is an embedding.
	Now $\psi(x)=(x,0)$ and $r(x,y)=(x,0)$ give the required
	equivariant embedding and retraction.
\end{proof}

\begin{example} \label{ex:Cantor-retract}
The choice of $\varphi$ can depend on the action on $X$.
For instance, the coordinate-permutation action of $S_{\N}$ on $2^{\N}$
has a dense orbit, whereas its two constant sequences form a trivial two-point
system. They cannot be an equivariant retract for this action
\cite[Example~3.7]{MeSc01}.
\end{example}

\begin{example} \label{ex:two-sequences}
Separate continuity would not suffice in Theorem~\ref{t:Eq-Cantor}. Give
$G=\bigoplus_{n\in\N}\Z/2\Z$ the topology inherited from $2^{\N}$. On the
disjoint union of two convergent sequences $a_n\to a$ and $b_n\to b$, let
the $n$-th generator $g_n$ interchange $a_n,b_n$ and fix the other points.
Each translation and each orbit map is continuous. Yet $g_n\to e$ and
$g_na_n=b_n\to b\ne a$. An equivariant embedding in the evaluation action
would imply joint continuity on this subspace.
\end{example}

\begin{cor} \label{c:universal-na}
	$H(C)$ is universal in the class of all non-archimedean separable metrizable groups.
\end{cor}

The symmetric group $S_{\N}$ with the pointwise topology is also universal in this class
\cite[Theorem~5.1]{MS1}. In both groups the image of a Polish group is closed.

\begin{remark} \label{r:stone-duality-Cantor}
	The universality of $H(C)$ also follows by Stone duality. Each permutation in
	$S_{\N}$ acts on the countably many free generators of the free Boolean algebra.
	The induced coordinate permutations on its Stone space give a topological
	embedding $S_{\N}\hookrightarrow H(2^{\N})$.
\end{remark}
\begin{samepage}
\begin{exer} \label{ex:fixed-Cantor}
	Let $G$ be a second countable Hausdorff non-archimedean group.
	\ben
	\item Construct a \emph{single} faithful continuous action of $G$ on
	the Cantor set into which every compact metrizable zero-dimensional
	$G$-space embeds equivariantly.
	\item Can one require in addition that every nonempty such space
	be an equivariant retract, even for $G=\Z/2\Z$?
	\een
\end{exer}
\end{samepage}

\sk
\section{Compact \texorpdfstring{$G$}{G}-spaces which are not automorphizable}

Let $G$ act on $X$, let $\emptyset\ne M\subseteq G$ and let $\U$ be a compatible
Hausdorff uniformity on $X$. A pair $(a,b)$ is \textit{regionally $M$-proximal},
written $(a,b)\in Q_M$, if for every $\eps\in\U$, $O_1\in N_a$, $O_2\in N_b$
there is $g\in M$ such that $gO_1$ and $gO_2$ are $\eps$-near, i.e.,
$\eps(gO_1)\cap\eps(gO_2)\ne\emptyset$. Otherwise $(a,b)$ is \textit{regionally
$M$-distal}. If $Q_M=\Delta_X$, we call $(X,\U)$ \textit{regionally $M$-distal}.

In \cite[Definition~3.1]{Me-FreeTGr96} we called the following pairs
\textit{regionally $M$-pseudoproximal}.

\begin{defin} \label{d:*-distal}
	A pair $(a,b)\in X\times X$ is \textit{regionally chain $M$-proximal},
	written $(a,b)\in Q^c_M$\index[s]{$Q^c_M$}, if there exists a finite
	sequence $a=x_0,x_1,\dots,x_n=b$ with the following property.
	\begin{itemize}
		\item [($*^M$)] For every $\eps\in\U$ and every choice of $O_i\in N_{x_i}$,
		$0\leq i\leq n$, there exists a single $g\in M$ such that $gO_i$
		and $gO_{i+1}$ are $\eps$-near for all $0\leq i<n$.
	\end{itemize}
	The two links at $x_i$ may use different points of $O_i$.
	We call $(a,b)$ \textit{regionally chain $*$-proximal},
	written $(a,b)\in Q^c_*$\index[s]{$Q^c_*$}, if
	\begin{itemize}
		\item [($*$)] $(a,b)\in Q^c_V$ for every $V\in N_e(G)$.
	\end{itemize}
	The chain may depend on $V$ but is fixed before $\eps$ and the $O_i$ are chosen.
	Thus $Q^c_*=\bigcap_{V\in N_e(G)}Q^c_V$.
	If $Q^c_*=X\times X$ or $Q^c_*=\Delta_X$, we call $(X,\U)$
	\textit{regionally chain $*$-proximal}\index[t]{regionally chain $*$-proximal}
	or \textit{regionally chain $*$-distal}\index[t]{regionally chain $*$-distal}, respectively.
\end{defin}

If a single chain worked for every $V\in N_e(G)$, joint continuity at
$(e,x_i)$ and $(e,x_{i+1})$ would force $x_i=x_{i+1}$ for each $i<n$.

Both $Q^c_M$ and $Q^c_*$ are reflexive and symmetric. Always $Q_M\subseteq Q^c_M$.
If $M$ contains an identity neighborhood, then $Q^c_*\subseteq Q^c_M$.
If $M=M^{-1}$ acts uniformly equicontinuously, then $Q^c_M=Q_M=\Delta_X$
by uniform equicontinuity of the inverses. Thus $Q^c_*=\Delta_X$ if $G$ is
discrete, or if $G$ is locally compact and $X$ is compact
(use a compact symmetric identity neighborhood and Exercise~\ref{exer:K-equic}).

\begin{exer} \label{exer:reg-ch-1}
	Let $A_n=\{i/n:i=0,\dots,n\}\subset I=[0,1]$, $n\geq 1$, and let
	$G_n\leq H(I)$ be its pointwise stabilizer (compact-open topology).
	Show that $Q^c_*=I^2$ for the $G_n$-space $I$ with its canonical uniformity. For $n\geq 3$ show that
	$(0,1)\notin Q_{G_n}$ and hence $Q_{G_n}\subsetneq Q^c_{G_n}$.
\end{exer}
\emph{Hint.} For $a<b$ and $V\in N_e(G_n)$ take a partition containing
$A_n\cup\{a,b\}$ so fine that every increasing homeomorphism fixing its vertices lies in $V$.
In each subinterval between $a$ and $b$ move two interior points from the
prescribed endpoint neighborhoods arbitrarily close together by an increasing
piecewise linear homeomorphism fixing the endpoints. Paste these maps and extend
by the identity. For $n\geq 3$ the first and last grid intervals are invariant
and positively separated. Note that $Q^c_{\{e\}}=\Delta_I\ne Q^c_*$.

\begin{lem} \label{l:dist}
	Let $f\colon  (X_1,\U_1) \to (X_2,\U_2)$ be a uniform $G$-map. Then
	\begin{enumerate}
		\item $(a,b) \in Q_M^c(X_1,\U_1) \Rightarrow (f(a),f(b)) \in Q_M^c(X_2,\U_2)$.
		\item $(a,b) \in Q_*^c(X_1,\U_1) \Rightarrow (f(a),f(b)) \in Q_*^c(X_2,\U_2)$.
	\end{enumerate}
\end{lem}

\begin{cor} \label{c:distal}
	If $(X,\U)$ is regionally chain $*$-distal then every uniform $G$-subspace $(Y,\U|_Y)$ is also regionally chain $*$-distal.
\end{cor}

\begin{thm} \label{t:*-distal} \cite[Theorem~3.5]{Me-FreeTGr96}
Let $X$ be a Hausdorff topological $G$-group. Then $(X,\U)$ is regionally chain
$*$-distal for each $\U\in\{\U_R,\U_L,\U_{L\vee R}\}$.
\end{thm}
\begin{proof}
	First let $\U=\U_R$ and suppose that $(a,b)\in Q^c_*$ with $a\ne b$.
	By joint continuity choose a nbd $O$ of $ab^{-1}$, $W\in N_e(X)$
	and $V\in N_e(G)$ with $VO\cap W=\emptyset$.
	Fix a chain $a=x_0,\ldots,x_n=b$ witnessing $(a,b)\in Q^c_V$
	in Definition~\ref{d:*-distal}. Since
	$\prod_{i=0}^{n-1}(x_ix_{i+1}^{-1})=ab^{-1}$, continuity gives
	nbds $O_i$ of $x_i$ such that
	\[
	\prod_{i=0}^{n-1}(u_i v_{i+1}^{-1})\in O
	\qquad(u_i\in O_i,\ v_{i+1}\in O_{i+1}).
	\]
	Choose a symmetric $D\in N_e(X)$ with $D^{2n}\subseteq W$.
	Apply $(\ast^V)$ to the $O_i$ and the entourage
	$\{(x,y):xy^{-1}\in D\}$. For a single $g\in V$ we obtain
	$u_i\in O_i$, $v_{i+1}\in O_{i+1}$ with
	$g(u_i)g(v_{i+1})^{-1}\in D^2$ for every $i<n$.
	Multiplying in order gives an element of $W$ which also belongs
	to $gO$, since $g$ acts by an automorphism. This is a contradiction.

Apply Lemma~\ref{l:dist} to inversion $(X,\U_L)\to(X,\U_R)$ and to the identity
$(X,\U_{L\vee R})\to(X,\U_R)$. Both are injective uniform $G$-maps.
\end{proof}

\begin{cor} \label{c:dist2}
Every automorphizable uniform $G$-space	$(X,\U) \in AUnif^G$ is regionally chain $*$-distal.
\end{cor}
\begin{proof}
	Combine Theorem \ref{t:*-distal} and Corollary \ref{c:distal}.
\end{proof}

\begin{cor} \label{c:dist3}
	Let $(X,\U)$ be regionally chain $*$-proximal. Then every uniform $G$-map
	$(X,\U)\to (Y,\xi)$ into a $G$-group $Y$ is constant for each
	$\xi\in\{\U_R,\U_L,\U_{L\vee R}\}$.
\end{cor}
\begin{proof}
	Apply Lemma~\ref{l:dist} and Theorem~\ref{t:*-distal}.
\end{proof}

\begin{example} \label{ex:HnotA}\label{r:CompactNotAut} \cite[Example~3.7]{Me-FreeTGr96}
	Let $X=S_n$ be the $n$-dimensional sphere or $X=I^n$ the $n$-dimensional
	cube, $n\geq 1$. Let $G=H(X)$ with the compact-open topology. Then
	\begin{enumerate}
		\item $X$ is regionally chain $*$-proximal.
		\item Every continuous $G$-map $f\colon X\to Y$ into a $G$-group $Y$ is constant.
	\end{enumerate}
\end{example}
\begin{proof}
	(1) Let $a\ne b$ in $X$ and $h\in G_1$ (Exercise~\ref{exer:reg-ch-1}).
	In the cube reparametrize the segment from $a$ to $b$ by $h$.
	In each varying coordinate conjugate $h$ by $t\mapsto (1-t)a_j+tb_j$
	and extend by the identity to $I$. Leave the other coordinates unchanged.
	On the sphere take a meridian arc from $a$ to $-a$ through $b$.
	On every meridian replace the polar angle $\pi t$ by $\pi h(t)$.

	In both cases the homomorphism $G_1\to H(X)$ is continuous, since uniform
	convergence to the identity on $I$ implies uniform convergence to the identity on $X$.
	The segment or the meridian arc gives a uniform $G_1$-embedding $I\to X$.
	Pull back $V\in N_e(G)$ and use Exercise~\ref{exer:reg-ch-1}
	and Lemma~\ref{l:dist}(1).

	(2) Since $X$ is compact, $f$ is uniformly continuous. Apply Corollary~\ref{c:dist3}.
\end{proof}

\begin{remark} \label{r:HnotA}
	For $G=H(S_n)$ the sphere is a coset $G$-space by Fact~\ref{f:Effros} (Effros).
	Thus Example~\ref{ex:HnotA} gives $ATych^G\ne HTych^G$,
	$ATych^G\ne Tych^G$ and $AUnif^G\ne Unif^G$.
\end{remark}

\begin{problem} \label{p:G/H}\openquestionindex{p:G/H}{automorphizability and linearizability of $G/H$}
Under what conditions on a coset $G$-space $G/H$ does each of
the following hold?
\begin{itemize}
\item[(a)] $G/H\in ATych^G$, that is, $G/H$ is automorphizable.
\item[(b)] $(G/H,\mathcal{U}_R)\in AUnif^G$.
\item[(c)] $G/H\in LTych^G$.
\end{itemize}
\end{problem}

\textbf{For a closed neutral subgroup $H$, (c) and hence (a) hold.}
\begin{proof}
	By neutrality \cite{RD}, for each $U\in N_e(G)$ take $V\in N_e(G)$
	with $V\subseteq U$ and $HV\subseteq UH$. The $G$-invariant sets
	$D_U=\{(gH,guH):g\in G,\ u\in U\}$ form a base of the compatible
	uniformity $\L/H$. Indeed, $VH/H\subseteq D_V(H)\subseteq UH/H$
	and $D_V^2\subseteq D_{U^2}$. Thus $G$ acts uniformly equicontinuously
	on $(G/H,\L/H)$, and Theorem~\ref{t:discussion1} gives (c).
\end{proof}

For locally precompact $G$ all three assertions hold for every closed $H$
by Exercise~\ref{e:G/H} and Corollary~\ref{c:locpre-linear}.

Part (a) of Problem~\ref{p:G/H} does not imply (c), even for Polish
coset spaces. A topological group is \emph{balanced}\index[t]{balanced group}
(or SIN) if it has a base at $e$ of
conjugation-invariant nbds.

\begin{example}\label{t:diag-balanced} \AIproofmark[OpenAI Codex]
Let $H=H_+(I)$ be the Polish group of increasing homeomorphisms of
$I=[0,1]$ with the compact-open topology. For $G=H\times H$ the coset
$G$-space $X=G/\Delta_H\simeq H$, with $(a,b)u=aub^{-1}$, is
$G$-automorphizable. Yet every continuous $G$-map of $X$ into a balanced
$G$-group, in particular into an abelian $G$-group, is constant.
\end{example}
\begin{proof}
For the action of Lemma~\ref{l:diag}, the orbit map $(a,b)\mapsto ab^{-1}$
has the section $u\mapsto(u,e)$.
Let $\sigma$ interchange the factors of $G$. For the conjugation action
of $G$ on $G\rtimes\langle\sigma\rangle$, the map
$u\mapsto(u,u^{-1})\sigma$ is a $G$-embedding. Indeed, conjugation
by $(a,b)$ sends $(e,e)\sigma$ to $(ab^{-1},ba^{-1})\sigma$
(cf.~\cite[proof of Theorem~2.1]{PU}).

Let $f\colon H\to A$ be a continuous $G$-map into a balanced $G$-group.
Write $d_f(u,v)=f(u)^{-1}f(v)$ and
$B_\eta=\{(a,b)\in G:\max(\|a-e\|_\infty,\|b-e\|_\infty)<\eta\}$.

\emph{Claim.} For every $W\in N_e(A)$ there is $\delta>0$ such that
$d_f(u,v)\in W$ whenever $u=v$ off a closed interval $J$ with
$|J|,|u(J)|<\delta$.

Choose $P\in N_e(A)$ and $\delta>0$ with $g^{-1}P\subseteq W$ for
$g\in B_\delta$. Then $h=vu^{-1}$ fixes every point off $u(J)$.
Following Herman~\cite[Ch.~VII, \S2, p.~93]{Herman79}, put
$c_n(t)=n^{-1}\sum_{k=0}^{n-1}h^k(t)$. Then $c_n\in H$ is the identity
off $u(J)$ and $\|c_nhc_n^{-1}-e\|_\infty\leq 1/n$, since
$c_n(h(t))-c_n(t)=(h^n(t)-t)/n$. Thus
$g_n=(c_n,u^{-1}c_nu)\in B_\delta$ fixes $u$ and
$g_nv=c_nhc_n^{-1}u\to u$. Hence $g_nd_f(u,v)\to e_A$, so $d_f(u,v)\in g_n^{-1}P\subseteq W$
for large $n$.

Fix $U\in N_e(A)$. Choose $D,V\in N_e(A)$ and $0<\eta<1$ with
$D^4\subseteq U$ and $g^{-1}V\subseteq D$ for $g\in B_\eta$.
Cover $I$ by the relative interiors of two finite families
$\mathcal I_0,\mathcal I_1$ of closed intervals of length $<\eta$,
pairwise disjoint within each family. Take, for instance, intervals
of radius $2/(3N)$ about $k/N$, $0\leq k\leq N$, intersected with $I$,
for large $N$, and separate them according to the parity of $k$.
Let $\lambda$ be a Lebesgue number of this cover.

For piecewise linear $z\in H$ we can join $e$ to $z$ by a finite
chain $e=u_0,\ldots,u_m=z$
in which $u_{i-1}=u_i$ off $J_i$ and $|J_i|,|u_{i-1}(J_i)|<\lambda$.
Indeed, subdivide $I$ at $0=t_0<\cdots<t_l=1$, including the breakpoints
of $z$, so that $t_{j+1}-t_{j-1},z(t_{j+1})-z(t_{j-1})<\lambda$. The knot values
$0=y_0<\cdots<y_l=1$ with $y_{j+1}-y_{j-1}<\lambda$ form an open convex
set in the internal coordinates. Subdivide the segment from $(t_j)$ to
$(z(t_j))$ finely enough to change one coordinate at a time within
this set. For the linear interpolants, a change at $t_j$ affects only
$[t_{j-1},t_{j+1}]$.

Choose a conjugation-invariant $W\in N_e(A)$ with $W^m\subseteq V$
and take $\delta$ from the claim. For $r=0,1$ choose $b_r\in H$ moving
points by less than $\eta$ and shrinking every member of $\mathcal I_r$
to length $<\delta$. Map each interval linearly onto a short subinterval
of itself, fixing $0,1$ where applicable, and interpolate across the gaps.
Assign each $i$ to a pair $(r,s)$ such that $J_i$ and $u_{i-1}(J_i)$
lie in members of $\mathcal I_r$ and $\mathcal I_s$, respectively.
For $g_{rs}=(b_s,b_r)$ the corresponding intervals become $b_r(J_i)$
and $b_su_{i-1}(J_i)$, both of length $<\delta$. By the claim and equivariance,
$d_f(u_{i-1},u_i)\in T_{rs}:=g_{rs}^{-1}W$.

Each $T_{rs}$ is conjugation-invariant, so $T_{rs}a=aT_{rs}$ for
all $a\in A$. Thus the four \emph{sets} commute under multiplication.
Since $T_{rs}^m=g_{rs}^{-1}(W^m)\subseteq D$, we get
$d_f(e,z)=\prod_{i=1}^m d_f(u_{i-1},u_i)\in D^4\subseteq U$.
As $U$ was arbitrary, $f$ is constant on the dense subgroup of
piecewise linear homeomorphisms, hence on $H$.
\end{proof}

\begin{problem}[Pestov] \label{p:Pest-GrAmb}\openquestionindex{p:Pest-GrAmb}{automorphizability of the greatest ambit (Pestov)}
	Which topological groups $G$ have a $G$-automorphizable greatest ambit?
\end{problem}

For locally precompact $G$ the answer is positive by Corollary~\ref{c:locpre-linear}.
For non-archimedean $G$, $\beta_G G$ is zero-dimensional by
Lemma~\ref{l:firstpart}(3), so Theorem~\ref{thm:auna} applies.

\begin{example} \label{ex:GrAmb-circle}
	For $G=H_+(\T)$ the greatest ambit $\beta_G G$ is not $G$-automorphizable.
	Indeed, a minimal $G$-subspace of $\beta_G G$ is a universal minimal $G$-flow,
	hence $G$-isomorphic to $\T$ by Pestov \cite[Theorem~6.6]{Pest-old}.
	The homeomorphisms used in the proof of Example~\ref{ex:HnotA} for $S_1$
	preserve orientation. Thus every continuous $G$-map from $\beta_G G$ into
	a $G$-group is constant on this subspace.
\end{example}

\sk
\section{Equivariant linearizations}

Throughout this section uniformities are separated and compatible with the
given topology. A Banach $G$-space is a Banach space with a jointly
continuous linear $G$-action.

\begin{prop} \label{p:ActBanach}
	Let $G$ act continuously and linearly on a normed space $V$.
	For every $g_0\in G$ there are $U\in N_{g_0}(G)$ and $c>0$ such that
	$\|g\|\leq c$ for all $g\in U$.
\end{prop}
\begin{proof}
	By continuity at $(g_0,0)$, there are $U\in N_{g_0}(G)$ and $\dl>0$
	such that $\|gv\|\leq1$ whenever $g\in U$ and $\|v\|\leq\dl$.
	By homogeneity, the operator norm satisfies $\|g\|\leq1/\dl$ on $U$.
\end{proof}

We write $\gxa\in BTych^G$\index[s]{$BTych^G$ Banach linearizable $G$-spaces}
if $X$ embeds equivariantly into a Banach $G$-space. Similarly,
$\lan G,(X,\U),\a\ran\in BUnif^G$ means that $(X,\U)$ admits a uniform
$G$-embedding into a Banach $G$-space. Clearly, $BTych^G\subseteq LTych^G
\subseteq ATych^G$ and $BUnif^G\subseteq LUnif^G\subseteq AUnif^G$.

\begin{prop} \label{p:BUnif}
	Let $\U$ be a metrizable uniformity on a $G$-space $X$.
	The following conditions are equivalent~\cite[Theorem~4.4]{Me-FreeTGr96}.
	\begin{itemize}
		\item [(a)] $\lan G,(X,\U),\a\ran\in BUnif^G$.
		\item [(b)] Some metric $d$ generating $\U$ has the following property.
		For each $g_0\in G$ there are $U\in N_{g_0}(G)$ and $c>0$ such that
		$d(gx,gy)\leq c\,d(x,y)$ for all $g\in U$ and $x,y\in X$.
		\item [(c)] $G$ has a countable cover $\{M_n\}_{n\geq1}$ such that
		(i) each $M_n$ acts $\U$-uniformly equicontinuously and
		(ii) some $M_n$ has nonempty interior.
	\end{itemize}
	If $G$ is Baire, (ii) can be omitted.
\end{prop}
\begin{proof}
	(a) $\Rightarrow$ (b). Use the metric induced by the norm and
	Proposition~\ref{p:ActBanach}.

	(b) $\Rightarrow$ (c). Take $M_n=\{g\in G:d(gx,gy)\leq n\,d(x,y)
	\text{ for all }x,y\in X\}$. By (b) some $M_n$ contains a neighborhood of $e$.

	(c) $\Rightarrow$ (a). Take a metric $\rho\leq1$ generating $\U$.
	Set $A_0=\{e\}$ and $A_{n+1}=A_n^2\cup M_{n+1}$.
	The increasing cover $\{A_n\}$ also satisfies (c), and $A_nA_m\subseteq A_{n+m}$.
	If $a\in\operatorname{int} A_n$ and $g_0a^{-1}\in A_m$, then
	$g_0\in\operatorname{int} A_{m+n}$. Thus the interiors cover $G$.
	Put
	\[
	d_n(x,y)=\sup_{g\in A_n}\rho(gx,gy),\qquad
	d(x,y)=\sum_{n=1}^{\infty}2^{-n}d_n(x,y).
	\]
	Each $d_n$ is uniformly continuous and $\rho\leq d_n\leq1$.
	Hence the series converges uniformly and $d$ generates $\U$.
	For $g\in A_m$, $d_n(gx,gy)\leq d_{n+m}(x,y)$, so
	$d(gx,gy)\leq2^m d(x,y)$.

	Adjoin a $G$-fixed point $z$ at distance $1$ from $X$.
	As in Proposition~\ref{l:AE}, the Arens--Eells map $x\mapsto x-z$
	into $A(X\cup\{z\})$ is an isometric $G$-embedding.
	By~\eqref{eq:ArensEells}, $\|g\|\leq2^m$ for $g\in A_m$.
	The orbit maps of molecules are continuous. The local operator bounds
	therefore give joint continuity on the Banach completion by density.

	For the Baire assertion, replace $M_n$ by $\overline{M_n}$.
	By continuity of the orbit maps, (i) passes to the closures, and
	one of them has nonempty interior.
\end{proof}

\begin{prop} \label{p:LC-BTych} \cite[Theorem~4.5]{Me-FreeTGr96}
	Let $G$ be locally compact and $\sigma$-compact. If $\U$ is a metrizable
	uniformity on a $G$-space $X$ and each $g$-translation is $\U$-uniformly
	continuous, then $(X,\U)\in BUnif^G$.
\end{prop}
\begin{proof}
	By Theorem~\ref{t:myBaire}, $(X,\U)\in Unif^G$. By Exercise~\ref{exer:K-equic}(2),
	every compact subset of $G$ acts uniformly equicontinuously.
	Apply Proposition~\ref{p:BUnif} to a countable compact cover of the Baire group $G$.
\end{proof}

\begin{defin} \label{d:P-Lipsc} \cite[Definition~4.1]{Me-FreeTGr96}
	Let $P=\{\rho_i:i\in M\}$ be a family of pseudometrics generating $\U$ on $X$.
	\ben
	\item An action of $G$ on $X$ is \emph{$P$-Lipschitz} if for every
	$i\in M$ and $g_0\in G$ there are $c>0$, $j\in M$ and $V\in N_{g_0}(G)$ such that
	\[
	\rho_i(gx,gy)\leq c\,\rho_j(x,y)\qquad (g\in V,\ x,y\in X).
	\]
	\item It is \emph{weakly $P$-Lipschitz} if in (1) the estimate is
	required only for pairs with $\rho_i(x,y)\ne0$.
	\een
\end{defin}

The next two results characterize uniform $G$-linearizability.
Lemma~\ref{l:LUnif-necess} strengthens~\cite[Theorem~4.2]{Me-FreeTGr96},
where only the weak condition is asserted.

\begin{thm} \label{t:P-Lipsch} \cite[Theorem~4.3]{Me-FreeTGr96}
	Let $G$ act on $(X,\U)$ with continuous orbit maps. If the action is
	$P$-Lipschitz for some family $P$ of pseudometrics generating $\U$,
	then $(X,\U)\in LUnif^G$.
\end{thm}
\begin{proof}
	We may include the zero pseudometric in $P$. Taking $c\geq1$ in Definition~\ref{d:P-Lipsc}, we may replace each
	$\rho_i$ by $\min(1,\rho_i)$ and close $P$ under finite maxima.
	Both $\U$ and the Lipschitz condition are preserved.
	Adjoin a $G$-fixed point $z$ with $\rho_i(x,z)=1$ for all $x\in X$ and $i\in M$.

	Endow $E=A(X\cup\{z\})$ with the seminorms $\bar\rho_i$ defined
	by~\eqref{eq:ArensEells} with $d=\rho_i$. Since $\bar\rho_i(x-y)=\rho_i(x,y)$
	\cite[\S 2, (5)]{AE}, $x\mapsto x-z$ is a uniform $G$-embedding.
	These seminorms separate molecules. Indeed, for $u\ne0$ choose $\rho_i$
	separating the points of its finite support. The image of $u$ in the
	molecule space of the metric quotient by $\rho_i$ is nonzero and its
	norm is at most $\bar\rho_i(u)$.

	By~\eqref{eq:ArensEells} the estimate in Definition~\ref{d:P-Lipsc}(1)
	gives $\bar\rho_i(gu)\leq c\,\bar\rho_j(u)$ for $g\in V$, $u\in E$.
	Thus the linear action is quasibounded with uniformly continuous translations.
	Its orbit maps are continuous by linearity. Exercise~\ref{l:q-cont}
	gives joint continuity, hence $E\in Unif^G$ by Definition~\ref{d:qb}(2).
\end{proof}

\begin{lem} \label{l:LUnif-necess}
	If $(X,\U)\in LUnif^G$, the action is $P$-Lipschitz for some family
	$P$ of pseudometrics generating $\U$.
\end{lem}
\begin{proof}
	Regard $X$ as a uniform $G$-subspace of a locally convex linear $G$-space $E$.
	Let $p$ be a continuous seminorm on $E$ and $g_0\in G$.
	By continuity at $(g_0,0)$ there are $V\in N_{g_0}(G)$ and a continuous
	seminorm $q$ such that $q(a)\leq1$ implies $p(ga)\leq1$ for all $g\in V$.
	If $q(a)>0$, apply this to $a/q(a)$. If $q(a)=0$, apply it to $ta$ for
	every $t>0$. In either case $p(ga)\leq q(a)$ for $a\in E$, $g\in V$.
	Now take $\rho_p(x,y)=p(x-y)$ for all continuous seminorms $p$ on $E$.
\end{proof}

\begin{ex} \label{ex:AnotL} \cite[Example~4.7]{Me-FreeTGr96}
	There exists a $G$-group $X$ which is not $G$-linearizable.
	Thus in general $ATych^G\ne LTych^G$.
\end{ex}
\textbf{Construction.}
Let $X$ be the Lebesgue measure algebra of $I=[0,1]$, consisting of
measurable sets modulo null sets. Under symmetric difference $\Delta$ it is a separable
abelian group with the complete invariant metric $d(A,B)=\lambda(A\Delta B)$,
where $\lambda$ denotes Lebesgue measure. Bessaga and Pe\l czy\'nski proved
that $X$ is homeomorphic to $\ell_2$ (\emph{Studia Math.} 44 (1972),
Corollary~5.3, p.~614, see also~\cite{BP}).

Let $G$ consist of all increasing bi-Lipschitz homeomorphisms of $I$.
Both $h$ and $h^{-1}$ preserve null sets, so $h[A]=[hA]$ defines an
automorphism of $X$, with $d(hA,hB)\leq\operatorname{Lip}(h)\,d(A,B)$.
The map $\varphi\colon I\to X$ taking $t$ to the class of $[0,t]$ is
isometric and equivariant. Thus $G$ acts faithfully on $X$. Give $G$ the metric of uniform convergence on $X$,
\[
D(h,k)=\sup_{A\in X}d(hA,kA).
\]
The metric $D$ is right invariant. Left translations are Lipschitz and
$D(h^{-1},e)=D(h,e)$. Thus $G$ is a topological group.
The action on $X$ is jointly continuous since
$d(hA,kB)\leq D(h,k)+\operatorname{Lip}(k)\,d(A,B)$.

\begin{proof}
	We show that every continuous $G$-map $f\colon I\to E$ into a Hausdorff
	locally convex linear $G$-space is constant. Given a continuous seminorm
	$p$ on $E$, take $q$ and $V\in N_e(G)$ as in the proof of
	Lemma~\ref{l:LUnif-necess}. If $h$ is the identity outside an interval
	$J$, then $D(h,e)\leq\lambda(J)$. Thus for $J$ sufficiently short all
	such $h$ belong to $V$.

	For $u<v$ in the interior of $J$ and $u<w<v$, choose a piecewise linear
	$h\in G$ fixing $u$, sending $w$ to $v$ and equal to the identity off $J$.
	Then
	\[
	p(f(v)-f(u))=p\big(h(f(w)-f(u))\big)\leq q(f(w)-f(u))\longrightarrow0
	\quad(w\downarrow u).
	\]
	Hence $f$ modulo $\ker p$ is locally constant on $(0,1)$ and therefore
	constant on $I$ by connectedness and continuity. As $p$ was arbitrary,
	$f$ is constant. Since $\varphi$ embeds $I$ equivariantly into $X$,
	the assertion follows.
\end{proof}

\sk
For a locally compact group $G$ and a topological space $Y$, the action
$(gf)(t)=f(tg)$ on $C_c(G,Y)$ is jointly continuous (cf.~Exercise~\ref{exer:co}).
For a uniform space $(Y,\xi)$ the uniformity $\xi_c$ of compact convergence
induces the compact-open topology. If $Y$ is locally convex and $\xi$ is its
additive uniformity, then $C_c(G,Y)$ is locally convex with additive uniformity $\xi_c$.

\begin{exer}\label{ex:compact-convergence}
	Let $G$ be locally compact and $(X,\U)$ a uniform space.
	\ben
	\item Show that $(C_c(G,X),\U_c)\in Unif^G$.
	\item If $(X,\U)\in Unif^G$, show that $x\mapsto\pi_x$, where $\pi_x(t)=tx$,
	is a uniform $G$-embedding of $(X,\U)$ into $(C_c(G,X),\U_c)$.
	\een
	\emph{Hint.} In (1) use $KL$ for compact $K$ and a compact neighborhood $L$ of $g_0$.
	In (2) use Exercise~\ref{exer:K-equic}(2) and evaluation at $e$.
\end{exer}

\begin{thm} \label{t:unLin}\label{t:de Vries}
	Let $G$ be locally compact. Every Tychonoff $G$-space $X$ is
	$G$-linearizable (de Vries~\cite[Proposition~8.1.4]{Vr-book75},
	Smirnov~\cite{Smirnov76}). In fact $(X,\U_{max})\in LUnif^G$\index[s]{$\U_{max}$}
	and
	\[
	LUnif^G=AUnif^G=Unif^G,\qquad
	LTych^G=ATych^G=HTych^G=Tych^G=[Tych]^G.
	\]
\end{thm}
\begin{proof}
	Let $(X,\U)\in Unif^G$. Take a uniform embedding $j\colon X\to E$
	into a locally convex space~\cite{AE}. By Exercise~\ref{ex:compact-convergence},
	$x\mapsto j\circ\pi_x$ is a uniform $G$-embedding into $C_c(G,E)$,
	since $f\mapsto j\circ f$ is a uniform embedding for compact convergence.
	This proves the first equality of classes.

	For every Tychonoff $G$-space $X$, Theorem~\ref{c:LCqB} gives
	$(X,\U_{max})\in Unif^G$. Hence $X\in LTych^G$.
	Now apply Proposition~\ref{p:incl-classes}.
\end{proof}

\begin{thm} \label{t:discussion1}
	Let $G$ act on $(X,\U)$ with continuous orbit maps. If the action is
	uniformly equicontinuous, then $(X,\U)$ is uniformly $G$-linearizable
	(hence uniformly $G$-automorphizable). More generally, this holds if $\U$
	is saturated and some neighborhood $U$ of $e$ acts uniformly equicontinuously.
\end{thm}
\begin{proof}
	Under the latter hypotheses the action is jointly continuous by
	Exercise~\ref{l:q-cont}. Let $\{d_i\}$ be a family of pseudometrics
	bounded by $1$ generating $\U$, and $F$ the family of all nonempty
	subsets of $G$ acting uniformly equicontinuously on $(X,\U)$.
	As in Lemma~\ref{l:Sigma}, put $d_{A,i}(x,y)=\sup_{a\in A}d_i(ax,ay)$
	for $A\in F$. These pseudometrics are uniformly continuous and generate
	$\U$, since $\{e\}\in F$.
	By saturation $F$ contains all singletons, and it is closed under products.
	Thus for each $g_0\in G$ we have $Ag_0U\in F$ and
	$d_{A,i}(gx,gy)\leq d_{Ag_0U,i}(x,y)$ for all $g\in g_0U$.
	Apply Theorem~\ref{t:P-Lipsch}.

	If $G\in F$, the $G$-invariant pseudometrics $d_{G,i}\geq d_i$ alone
	generate $\U$. If in addition $\U$ is metrizable, start with a single bounded
	metric to obtain $(X,\U)\in BUnif^G$ by Proposition~\ref{l:AE}.
\end{proof}

\sk
\section{Equivariant completion revisited}

\begin{thm} \label{t:bicompl-quasib} \cite[Theorem~3.1]{Me-ec94}
	Let $(G,(X,\U),\pi)\in Unif^G$. Denote by $\widehat G$ the Raikov
	completion of $G$ and by $(\widehat X,\widehat{\U})$ the completion of $(X,\U)$.
	Then $\pi$ extends uniquely to a continuous action
	$\widehat\pi\colon\widehat G\times\widehat X\to\widehat X$ such that
	$(\widehat G,(\widehat X,\widehat{\U}),\widehat\pi)\in Unif^{\widehat G}$.
\end{thm}
\begin{proof}
	By Theorem~\ref{l:completion2} we may first extend the action of $G$
	to $\widehat X$. Fix $s\in\widehat G$ and a closed entourage $E\in\widehat{\U}$.
	There are an open identity neighborhood $O$ in $\widehat G$ and
	$D\in\widehat{\U}$ with $vD\subseteq E$ for $v\in O\cap G$, where
	$vD=\{(vx,vy):(x,y)\in D\}$. Choose $h\in G$ with $s\in Oh$.
	For $W=Oh$ and $F=h^{-1}D\in\widehat{\U}$ we have
	\[
	gF\subseteq E\qquad(g\in W\cap G).
	\]

	Let $g_i\in G$ tend to $s$ and $x\in\widehat X$. Since $g_i^{-1}g_j\to e$,
	eventually $(x,g_i^{-1}g_jx)\in F$ and $g_i\in W$. Hence
	$(g_ix,g_jx)\in E$. Thus $(g_ix)$ is Cauchy. The same argument with
	two nets tending to $s$ shows that the limit $\widehat\pi(s,x)$
	is independent of the net. If also $x_i\to x$, then eventually
	$(g_ix_i,g_ix)\in E$, so $g_ix_i\to\widehat\pi(s,x)$.

	This gives a continuous extension from the dense subspace
	$G\times\widehat X$ into the regular space $\widehat X$
	\cite[Ch.~I, \S 8, no.~5]{Bourb1}. Uniqueness and the action laws
	follow by density \cite[Ch.~I, \S 8, no.~1]{Bourb1}.
	Since $E$ is closed, the displayed inclusion holds for all $g\in W$
	by density. Closed entourages form a base, proving uniformity.
\end{proof}

\begin{cor} \label{c:locpre-linear}
	For every locally precompact group $G$,
	\[
	LUnif^G=AUnif^G=Unif^G,\qquad
	LTych^G=ATych^G=HTych^G=Tych^G.
	\]
\end{cor}
\begin{proof}
	By Theorem~\ref{t:bicompl-quasib}, a uniform action extends to a
	uniform action of the locally compact group $\widehat G$ on $\widehat X$.
	Apply Theorem~\ref{t:unLin} and restrict the uniform linearization
	to $G$ and $X$. The second assertion follows from Theorem~\ref{t:Tyc}
	and Proposition~\ref{p:incl-classes}.
\end{proof}

Whether $Tych^G=[Tych]^G$ in this generality is a separate question
(Question~\ref{q:locPrecvgr}).

For a $\U$-uniform action, separate continuity suffices in
Theorem~\ref{t:bicompl-quasib} by Theorem~\ref{l:completion2}.
In Example~\ref{ex:beta} give $G$ the uniformity induced by $\beta G$.
Each translation is uniform, yet for nondiscrete $G$ the extended action
on the completion $\beta G$ is not jointly continuous.
The next example shows why quasiboundedness is needed even for complete $X$.

\begin{example} \label{ex:fine-rationals} \cite[Example~3.2]{Me-ec94}
	Let $\Q$ act by translations on $(\Q,\U_{max})$. This action is
	continuous and saturated. The fine uniformity $\U_{max}$ is complete,
	yet the action does not extend continuously to $\widehat{\Q}=\R$.
\end{example}
\begin{proof}
	Every $\U_{max}$-Cauchy filter has a limit $r\in\R$ in the usual metric.
	If $r\notin\Q$, the $\U_{max}$-uniformly continuous function
	$x\mapsto1/|x-r|$ would send it to a Cauchy filter tending to infinity.
	Thus $r\in\Q$, where $\U_{max}$ induces the usual topology.
	Every continuous $\R$-orbit in $\Q$ is connected,
	hence a singleton.
\end{proof}

\begin{prop} \label{p:BaireCompletion} \cite[Proposition~3.3]{Me-ec94}
	Let $G$ act continuously on a metrizable uniform space $(X,\U)$.
	If $\widehat G$ is Baire, the following are equivalent.
	\begin{itemize}
		\item [(a)] The action extends to a continuous $\widehat{\U}$-saturated
		action of $\widehat G$ on $\widehat X$.
		\item [(b)] $(X,\U)\in Unif^G$.
	\end{itemize}
\end{prop}
\begin{proof}
	(b) $\Rightarrow$ (a) follows from Theorem~\ref{t:bicompl-quasib}.
	For the converse, apply Theorem~\ref{t:myBaire} to the action of
	$\widehat G$ on the metrizable uniform space $(\widehat X,\widehat{\U})$
	and restrict to $G\times X$.
\end{proof}

\begin{prop} \label{p:sup-compl-gr} \cite[Proposition~3.6]{Me-ec94}
	Each of the following groups $G$ is Raikov complete (sup-complete).
	\begin{itemize}
		\item [(a)] The group $\Unif(X,\U)$ of all uniform automorphisms (unimorphisms) of
		a complete Hausdorff uniform space $(X,\U)$, with the topology of
		uniform convergence \cite[Ch.~X, \S 3, Ex.~16]{Bourb1}.
		This includes $H(K)$ with the compact-open topology for compact Hausdorff $K$.
		\item [(b)] The group $\Is(X,d)$ of all onto isometries of a complete
		metric space $(X,d)$, with the topology of pointwise convergence
		\cite[Ch.~X, \S 3, Ex.~19]{Bourb1}.
		\item [(c)] The group $\Aut(X)$ of all topological automorphisms of
		a locally compact group $X$, with the Birkhoff topology~\cite{DPS}.
	\end{itemize}
\end{prop}
\begin{proof}
	The natural actions are continuous. The action is equiuniform in (a) and isometric in (b).
	In (c) use the two-sided uniformity of $X$, complete by local compactness,
	and Proposition~\ref{p:allUnqb}. Thus in each case $(X,\U)\in Unif^G$.

	By Theorem~\ref{t:bicompl-quasib}, $\widehat G$ acts on $X$ by uniform
	automorphisms. By density these preserve the metric in (b) and
	multiplication in (c). This gives a homomorphism $r\colon\widehat G\to G$
	extending the identity on $G$.

	In (a), for each closed entourage $D$, the estimate $(x,gx)\in D$
	for all $x\in X$ holds on a neighborhood of $e$ in $G$ and hence on
	its closure in $\widehat G$. Thus $r$ is continuous. In (b) this follows
	from continuity of the orbit maps. In (c) joint continuity gives uniform
	convergence to the identity on compact sets for both $r(s)$ and $r(s)^{-1}$ as $s\to e$.
	The composite $\widehat G\xrightarrow{r}G\hookrightarrow\widehat G$
	is the identity by density. Hence $G=\widehat G$.
\end{proof}

\section{More about noncompactifiable actions}

\sk
\textbf{Topological $V$-groups. From failure of weak $G$-normality to non-$G$-Tychonoff spaces}

\sk

In this part we present results from \cite{MeSc98}. We assume that the group actions are jointly continuous.
We adapt the construction of Tree \cite{Tree} to the context of $G$-spaces.
Let $\gxa$ be a regular $G$-space.
We describe the construction of a related $G$-space $\lan G, X^+, \a^+ \ran.$
We assume that there are disjoint closed $G$-subspaces $C, D \subset X.$

Let $\omega = \N \cup \{0\}$ carry the discrete topology. Let $Y$ be the
quotient space formed from $X\times \om$ by identifying the pairs
$(c, 2i+1)$ and $(c, 2i+2)$ for $c\in C, i\in \om,$ and the pairs $(d, 2i)$
and $(d, 2i+1)$ for $d\in D, i\in\om.$
Let $p\colon  X\times \om \to Y$ be the quotient map.
For $n\in\om,$ let $i_n\colon  X \to X \times \om$ be the canonical injection $x\mapsto
(x, n).$

Fix a point $a \not\in Y,$ and let $X^+ = Y\cup\{a\}.$
Topologize $X^+$ by setting $Y$ to be an open subset with its quotient
topology and the $n$th basic nbd of $a$ to be
$$N_n(a) = \{a\}\cup p(i_{2n} (X \setminus C))\cup\bigcup\{p(i_m (X))\: m> 2n\}.$$
These sets decrease with $n$, and $N_n(a)\cap Y$ is open in $Y$ since
\[
p^{-1}(N_n(a)\cap Y)=((X\setminus C)\times\{2n\})\cup
                 (X\times\{m\in\om:m>2n\}).
\]

We now define a function $\a^+ \colon G\times X^+ \to X^+.$
For any $g\in G,$ set $\a^+(g,a) = a.$
For $p((x,n))\in Y,$ set $\a^+ (g, p((x,n))) = p(i_n(\a(g,x))).$
Note that $\a^+$ is well-defined because $C$ and $D$ are $G$-invariant.

\sk
\nt \textbf{Claim.} $\lan G, X^+,\a^+ \ran$ is a $G$-space.
\sk

\begin{proof}
	The action laws follow from those of $\a$. The quotient map $p$ is closed.
	Indeed, saturating a closed set in $X\times\om$ adds to each sheet only the
	closed traces from the adjacent sheets along $C$ and $D$. Each fiber has
	at most two points, so $p$ is perfect. Hence $\mathrm{id}_G\times p$ is
	a quotient map, and the jointly continuous action on the sheets descends to $Y$.
	At $a$ joint continuity follows from $GN_n(a)=N_n(a)$ for every $n\in\om$.
	For separately continuous $\a$ the same construction gives a separately
	continuous action, by descent of each translation and continuity of the orbit maps.
\end{proof}

\begin{defin}\label{d:weak-normal}
	A $G$-space $(G,X,\pi)$ is \emph{weakly $G$-normal}\index[t]{weakly $G$-normal}
	if every pair of disjoint closed $G$-invariant subsets of $X$ can be separated
	by a function from $C_\pi(X)$. For invariant sets, disjointness is equivalent
	to $\pi$-disjointness.
\end{defin}

\begin{thm} \label{t:+trick}
	Let $\gxa$ be a normal Hausdorff $G$-space with
	closed disjoint invariant subsets $C, D \subset X$ which are not
	separated by $C_{\a}(X)$.
	Then $\lan G, X^+, \a^+\ran$ is a
	normal (and, hence, Tychonoff) $G$-space which is not $G$-Tychonoff.
\end{thm}
\begin{proof}
	The closed surjection $p$ maps the normal Hausdorff space $X\times\om$
	onto a normal $T_1$-space $Y$. Indeed, separate the inverse images of
	two disjoint closed sets by open sets and take the complements of the
	images of their complements. Also $X^+$ is $T_1$, since every point
	of $Y$ misses some $N_n(a)$.

	Let $A,B$ be disjoint closed subsets of $X^+$, say $a\notin B$.
	Then $B$ lies in finitely many sheets, so $\overline{N_n(a)}\cap B$
	is empty for large $n$. Indeed, $p(X\times\{m:m\ge 2n\})$ is closed
	in $Y$ and meets only sheets of index at least $2n-1$.
	Separate $A\cap Y$ and $B$ by disjoint open sets $U,V$ in $Y$.
	If $a\in A$, replace them by $U\cup N_n(a)$ and
	$V\setminus\overline{N_n(a)}$. This proves normality.

	Put $C_k^+=p(i_k(C))$. Each $C_k^+$ is closed in $X^+$.
	If $X^+$ were $G$-Tychonoff, some $f\in C_{\a^+}(X^+)$ would vanish
	on $C_0^+$ and satisfy $f(a)=1$. Choose an odd $n$ so large that
	$f>1/2$ on $C_n^+$. Replacing $f$ by $\min\{2|f|,1\}$, we may assume
	$f=1$ there (Exercise~\ref{exer:Prop-pi-unif}).
	By equivariance $h_k=f\circ p\circ i_k$ belongs to $C_\a(X)$. Now
	\[
	h=\sum_{k=0}^n(-1)^{k+1}h_k\in C_\a(X).
	\]
	On $D$ the terms cancel in pairs starting with $h_0,h_1$.
	On $C$ the pairs start with $h_1,h_2$, leaving $h_n-h_0=1$.
	This contradicts the hypothesis.
\end{proof}

\begin{defin} \label{d:S-near}
	Let $\gxa$ be a $G$-space and $S\subseteq G.$ Subsets $A$ and $B$ of $X$ are said to be
	{\it $S$-near} if for
	every  pair $O_1,O_2$ of neighborhoods of $A$ and $B$, respectively,
	there exist $g_1,g_2 \in S$ such that $g_1O_1\cap g_2O_2 \neq \emptyset$,
	{\it i.e.,} $SO_1\cap SO_2\ne \emptyset.$
\end{defin}

\begin{lem} \label{l:S-near}
	Let $\gxa$ be a Hausdorff $G$-space with a fixed point $z$ and $S\subseteq G$.
	Let $x\in X\setminus\{z\}$ be such that $x$  and $z$
	are $S$-near.
	Set
	$$Y=X^2\setminus\{(z,z)\}, \ \ C=(\{z\}\times X)\setminus\{(z,z)\}, \ \
	D=(X\times \{z\})\setminus \{(z,z)\}.$$
	Define $\a': G\times Y\to Y$ by the ``one-coordinate'' action
	$\a'(g,(x,y))=(\a(g,x),y).$
	Then $\lan G,Y,\a'\ran$ is a $G$-space, and $C$ and $D$ are closed
	disjoint invariant $S$-near subsets of $Y$.
\end{lem}
\begin{proof}
	Only the statement about the $S$-nearness
	of $C$ and $D$ is non-trivial. Fix nbds $O_1$ and $O_2$ of $C$ and $D$,
	respectively.
	Since $(x,z)\in D,$ we have $(x,z)\in O_2$, and hence there are open nbds
	$O_x(x),O_z(z)$ of $x$ and $z$, respectively, such that
	$$(x,z)\in (O_x(x)\times O_z(z))\setminus \{(z,z)\}\subseteq O_2.$$
	If $z$ were isolated, the disjoint invariant neighborhoods $\{z\}$ and
	$X\setminus\{z\}$ would contradict $S$-nearness. Choose $y\in O_z(z)\setminus\{z\}$.
	Then $(z,y)\in O_1,$ so there are open nbds $O_z'(z),O_y(y)$ of
	$z$ and $y$, respectively, such that
	$$(z,y)\in (O_z'(z)\times O_y(y))\setminus\{(z,z)\}\subseteq O_1.$$
	By hypothesis, $x$ and $z$ are $S$-near, so there are $g_1,g_2 \in S$ such that
	$g_1O_x(x)\cap g_2O_z'(z)\ne\emptyset$. For any $w$ in this intersection,
	$(w,y)\in g_1O_2\cap g_2O_1$, since the action fixes the second coordinate.
	This proves $S$-nearness. The argument also applies to separately continuous actions.
\end{proof}

Say that $G$ acts on $(X,\U)$ \textit{locally uniformly equicontinuously} if there exists $U \in N_e$ such that $U$ acts $\U$-uniformly equicontinuously.

\begin{exer} \label{exer:Ginto-H-grAmbit}
	The action of $G$ on its greatest ambit $K=\beta_G G$ induces a topological group
	embedding $h\colon G\hookrightarrow\Homeo(K)$, where $\Homeo(K)$ has the
	compact-open topology. Evaluation at the distinguished point of $K$ gives the
	canonical embedding $G\hookrightarrow K$ (see \cite[Lemma~2.6]{MeSc98}).
\end{exer}

\begin{exer} \label{exer:NotLocEquic}
	The action of $G$ on $\beta_G G$ is locally uniformly equicontinuous if and only if $G$ is locally precompact.

	\emph{Hint.} Put $K=\beta_G G$ and use Exercise~\ref{exer:Ginto-H-grAmbit}.
	For a symmetric equicontinuous identity neighborhood $U$, apply Arzel\`a--Ascoli
	to the maps $h(u)$ and their inverses. Their limits in pairs are mutually inverse,
	so $\overline{h(U)}$ is a compact neighborhood in $\overline{h(G)}\subseteq\Homeo(K)$.
	Conversely, the action on $K$ extends to the Raikov completion of $G$.
	If this completion is locally compact, a compact identity neighborhood acts
	equicontinuously on $K$ (see \cite[Lemma~2.7]{MeSc98}).
\end{exer}

\begin{lem} \label{l:near-diagonal}
	Let $K$ be a compact Hausdorff $G$-space and $e\in U\subseteq G$.
	If $U$ does not act uniformly equicontinuously on $K$, then for the
	diagonal action on $K^2$ there are $U$-near points $(x,x)$ and
	$(a,b)$ with $a\ne b$.
\end{lem}
\begin{proof}
	Fix an open entourage $E$ such that for each entourage $D$ there are
	$(x_D,y_D)\in D$ and $g_D\in U$ with $(g_Dx_D,g_Dy_D)\notin E$.
	As $D$ decreases, a subnet of $(x_D,y_D,g_Dx_D,g_Dy_D)$ converges
	to some $(x,x,a,b)$ with $(a,b)\notin E$. Thus any nbd of $(x,x)$
	has a $U$-translate meeting any given nbd of $(a,b)$.
	Use $e\in U$.
\end{proof}

\begin{thm} \label{t:mainMeScarr}
	Let $G$ be a uniformly Lindel\"of topological group (that is, $l^u(G) = \aleph_0$) which is not locally precompact. Then there exists a Tychonoff $G$-space $X$ which is not $G$-Tychonoff (i.e., $G$ is not a V-group).
\end{thm}
\begin{proof}
	Since $G$ is not locally precompact, Exercise \ref{exer:NotLocEquic} implies that $G$ does
	not act locally uniformly equicontinuously on $X = \beta_G G.$

	We now build a $G$-space $X_U$ for every $U$ in a collection $\g$
	(of cardinality $\chi(G)$) of basic nbds of $e$ in $G.$
	By the approximation Theorem \ref{t:Eq-Mardesic-appr},
	$X$ is the $G$-limit of an inverse $G$-system of
	compact metrizable $G$-spaces $X_i \; (i \in I)$. Let $\U$ and
	$\U_i$ denote the unique uniformity on $X$ and $X_i$, respectively.

	Let $U\in \g$.
	If $U$ acted uniformly equicontinuously on every factor $X_i$, it would do so
	on $X$, since finite intersections of pullbacks of factor entourages form a base of $\U$.
	Choose a factor $X_i$ on which $U$ fails to act uniformly equicontinuously.
	By Lemma~\ref{l:near-diagonal}, the diagonal action on $X_i^2$ has
	$U$-near points $(x,x)$ and $(a,b)$ with $a\ne b$. Collapse the diagonal
	to a point $z$ in $Y_i=X_i^2/\Delta_{X_i}$. The quotient map is closed
	with compact fibers, so the action descends to a continuous action on $Y_i$.
	The point $z$ is fixed and is $U$-near the image of $(a,b)$.
	Apply Lemma~\ref{l:S-near} to obtain the space
	$X_U=Y_i^2\setminus\{(z,z)\}$ with the one-coordinate action.
	The two punctured axes $C^U,D^U$ are closed disjoint invariant
	$U$-near subsets of $X_U$.
	\sk
	Now form the topological $G$-sum $S=\oplus\{X_U:U\in \g\}$.
	Let $\a^*\colon G \times S \to S$ be the natural action.
	Define
	$$C=\bigcup_{U\in\g}C^U,\quad D=\bigcup_{U\in\g}D^U.$$
	Then $C$ and $D$ are closed disjoint invariant subsets of $S.$

	Each $Y_i$ is compact metrizable, being the quotient of a compact
	metrizable space by a closed subset. Thus each $X_U$ and hence $S$
	is metrizable. For any nbds $O_1,O_2$ of $C,D$ and any $U\in\g$,
	their traces on $X_U$ give $UO_1\cap UO_2\ne\emptyset$.
	By Lemma~\ref{l:pi-disjNecess}, $C,D$ cannot be separated by
	$C_{\a^*}(S)$. Theorem~\ref{t:+trick} now gives the required space $S^+$.
\end{proof}

Each $X_U$ is a nonempty open subspace of the compact metrizable space $Y_i^2$.
Thus the sum $S$ is locally compact and has weight $\chi(G)$. In the construction
of $S^+$, fix a base of $S\times\om$ of cardinality $w(S)$. The sets
$Y\setminus p((S\times\om)\setminus B)$, with $B$ a finite union of basic open sets,
form a base of $Y$ since $p$ is closed and each fiber is finite. Adjoining
the countable base at $a$ gives $w(S^+)\le w(S)$. Each sheet is a copy of $S$
since $p$ is closed and injective on the sheet. Hence $w(S^+)=w(S)\cdot\chi(G)$.
In particular, $w(S^+)=\aleph_0$ when $G$ is second countable.

The perfect image $Y$ of the locally compact space $S\times\om$ is locally compact.
If $S^+$ were locally compact at $a$ as well, Theorem~\ref{t:LocCom-G} would make
it $G$-Tychonoff. Thus $a$ is its only point of non-local compactness.

\begin{cor} \label{c:LocPrecompSecond}
A second countable group $G$ is locally precompact if and only if every separable
metrizable $G$-space admits a proper $G$-compactification.
\end{cor}
\begin{proof}
A second countable group is metrizable, so Theorem~\ref{t:LocPrecompMetr} gives the
forward implication. If $G$ is not locally precompact, the space $S^+$ constructed
in the proof of Theorem~\ref{t:mainMeScarr} is Tychonoff, has countable weight
and is not $G$-Tychonoff (see also \cite[p.~78]{MeSc98}). Thus $S^+$ is a separable
metrizable counterexample.
\end{proof}

\begin{cor} \label{t:PolishV} \cite{MeSc98,Scarr}
	Let $G$ be a Polish group. Then $G$ is a V-group if and only if $G$ is locally compact.
\end{cor}
\begin{proof}
	If $G$ is locally compact, apply de Vries' Theorem~\ref{t:LC-Vries}.
	A Polish group is Raikov complete, so local precompactness would make $G$
	locally compact. If $G$ is not locally compact, Theorem~\ref{t:mainMeScarr}
	applies since $G$ is uniformly Lindel\"of.
\end{proof}

\begin{exer} \label{l:cyclic-not-Vgr}
	There exists a cyclic (metrizable) topological group $G$ which is not a V-group.

	\emph{Hint.} Take a dense cyclic subgroup of Rolewicz's completely metrizable,
	nonlocally compact monothetic group and apply Theorem~\ref{t:mainMeScarr}
	(see \cite[Corollary~5.1]{MeSc98}).
\end{exer}

Local compactness of $G$ can be characterized in terms of $G$-normality.

\begin{thm} \label{t:LCgrG-norm}
	For every Hausdorff topological group $G$ the following are equivalent.
	\begin{enumerate}
		\item [(i)]
		Every jointly continuous action of $G$ on a normal Hausdorff space is $G$-normal.
		\item [(ii)]
		$G$ is locally compact.
	\end{enumerate}
\end{thm}
\begin{proof}
	For (ii) $\Rightarrow$ (i): see Theorem \ref{t:lc-norm}.

	Assume (i). By Proposition~\ref{notRaikovnot}, $G$ is Raikov complete.
	If $G$ were locally precompact, its Raikov completion, hence $G$ itself,
	would be locally compact. Suppose for a contradiction that $G$ is not
	locally compact. By Exercise~\ref{exer:NotLocEquic}, no $U\in N_e(G)$ acts
	uniformly equicontinuously on $X=\beta_G G$ with its unique uniformity $\U$.
	For each such $U$, Lemma~\ref{l:near-diagonal} gives $U$-near points
	$(x^U,x^U)$ and $(a^U,b^U)$ in $X^2$ with $a^U\ne b^U$. Form the topological
	$G$-sum $S=\oplus\{Y_U:U \in N_e(G)\}$, where each $Y_U$ is a copy of
	$X \times X$, with the ``two-coordinate'' action. Clearly, $S$
	is normal. Define
	$C=\{(x^U,x^U)_U:U \in N_e(G)\}$ and $D=\{(a^U,b^U)_U:U \in N_e(G)\}$.
	Let $\a^*$ denote the sum action. The sets $C,D$ are closed, and $GC$ lies
	on the diagonals while $GD$ lies off them. Thus $C,D$ are $\a^*$-disjoint.
	Given nbds $O_1,O_2$ of $C,D$ and $U\in N_e(G)$, use the summand indexed by $U$.
	There the two indicated points are $U$-near,
	so $UO_1\cap UO_2\ne\emptyset$. By Lemma~\ref{l:pi-disjNecess}, $C,D$
	are not separated by $C_{\a^*}(S)$. Hence $S$ is not $G$-normal, contrary to (i).
\end{proof}

\begin{question} \cite[Question~2.3]{Me-opit07} \label{q:locPrecvgr}\openquestionindex{q:locPrecvgr}{locally precompact and precompact V-groups, including $(\Z,\tau_p)$}
	Is there a locally precompact group $G$ which is not a V-group?
	In particular, consider the following cases.
	\begin{enumerate}
		\item Is $\Q$ with its usual topology a V-group (Question~\ref{q:SmirnovQ})?
		\item Is every precompact group a V-group (see Proposition~\ref{q:precGr})?
		\item Is the cyclic group $(\Z,\tau_p)$ with the $p$-adic topology a V-group?
	\end{enumerate}
\end{question}

For second countable $G$, Corollary~\ref{c:LocPrecompSecond} settles the test on
separable metrizable phase spaces. For every locally precompact $G$,
Remark~\ref{r:LocPrecompExt} covers Lindel\"of Tychonoff phase spaces.
Question~\ref{q:locPrecvgr} concerns arbitrary Tychonoff phase spaces.

In \cite[Question~3.3]{Me-opit07} I asked whether every separable
metrizable $\Q$-space is weakly $\Q$-normal.

\begin{prop} \label{q:weaklyGnormal}
Let $G$ be a locally precompact topological group. Then every
Lindel\"of Tychonoff $G$-space is weakly $G$-normal.
\end{prop}
\begin{proof}
	Suppose that $X$ is a Lindel\"of Tychonoff $G$-space with disjoint closed
	invariant subsets which cannot be separated by $C_\pi(X)$, where $\pi$ is the action.
	Since $X$ is normal, Theorem~\ref{t:+trick} gives a normal Tychonoff $G$-space
	$X^+$ which is not $G$-Tychonoff. But $X$ is Lindel\"of, and
	$X^+=\{a\}\cup\bigcup_{n\in\om}p(i_n(X))$ is Lindel\"of as a countable union
	of Lindel\"of subspaces. Hence Remark~\ref{r:LocPrecompExt} gives a proper
	$G$-compactification of $X^+$, a contradiction.
\end{proof}

\begin{question}[S. Antonyan and M. Sanchis] \cite[Question~1]{Ant-San} \label{q:locPs}\openquestionindex{q:locPs}{locally pseudocompact V-groups (Antonyan and Sanchis)}
	Is every locally pseudocompact group a V-group?
\end{question}

For locally pseudocompact $G$, Antonyan and Sanchis prove that every $G$-space
with the $b_f$-property admits a proper $G$-compactification
\cite[Theorem~5]{Ant-San}. This includes first-countable Tychonoff phase spaces.

\sk
\subsection{Some noncompactifiable semigroup actions}

The following construction and examples are from \cite[\S6]{Me-cs07}.
Even a discrete space with a jointly continuous action of a compact monoid
can fail to admit a proper semitopological compactification
(Example~\ref{ex:count}(4)).

\sk

\begin{lem} \label{key}
	Let $S \times X \to X$ be a monoidal action of a monoid $S$ (with
	the identity $e$).
	Assume that there exists a proper semitopological compactification
	$\nu\colon  X \hookrightarrow Y$ of $X$ which is $\{e\}$-topological
	(that is, the action $S \times Y \to Y$ is continuous at every
	$(e,y)$). If $F\subset X$ is a closed subset and $a\notin F$ then
	there exist neighborhoods $U(e)$, $V(F)$ and $O(a)$ such that $UV
	\cap UO =\emptyset$.
\end{lem}
\begin{proof} Since $\nu\colon  X \hookrightarrow Y$ is an embedding the closure
	$cl(\nu(F))$ of $\nu(F)$ in $Y$ does not contain the point
	$\nu(a)$. By the continuity of the action at every point $(e,y)$
	(making use the Hausdorff axiom) it follows that for every $b \in
	cl(\nu(F))$ there exist a neighborhood $U_b$ of $e$ and
	neighborhoods $O_b$ of $\nu(a)$ and $V_b$ of $b$ in $Y$ such that
	$U_bV_b \cap U_bO_b=\emptyset$. Now the standard compactness
	argument easily completes the proof.
\end{proof}

Let $S$ be a topological semigroup and $\pi\colon S\times X\to X$ a jointly
continuous action. Give the disjoint union $S\sqcup_\pi X$ the topological sum
topology. Define the multiplication by the following rules.

$a \circ b:=sx$ if $a=s \in S, \ b=x \in X$

$a \circ b:=s_1s_2$  if $a=s_1 \in S, \ b=s_2 \in S$

and

$a \circ b:=a$ if $a \in X$.

Then $(S \sqcup_{\pi} X, \circ)$ is a topological semigroup which
we call a {\it $\pi$-generated semigroup}.

\begin{lem} \label{l:constr}
	Let $S$ be a topological semigroup and $\pi\colon S\times X\to X$ a jointly continuous action. \ben
	\item
	The topological semigroup $P:=S \sqcup_{\pi} X$ is
	compactifiable (semi-compactifiable) if and only if $(S,X)$ is a
	compactifiable (resp.: semi-compactifiable) $S$-space
	and at the same time $S$ is a  compactifiable (resp.:
	semi-compactifiable) semigroup.
	\item
	The opposite topological semigroup $P^{op}:=(S \sqcup_{\pi}
	X)^{op}$ is compactifiable if and only if $S^{op}$ is a
	compactifiable semigroup and the topology of $X$ admits a system
	of $S$-contractive pseudometrics.

	\een
\end{lem}
\begin{proof}
	(1) A proper compactification of the left $P$-action on $P$ restricts,
	by taking the closures of $S$ and $X$, to proper compactifications of the
	two $S$-actions. This holds for both jointly and separately continuous compact actions.

	Conversely, let $\psi_1\colon S\hookrightarrow Y_1$ and $\psi_2\colon X\hookrightarrow Y_2$
	be proper compactifications of the two $S$-actions of the indicated kind.
	On $Y_1\sqcup Y_2$, let each $s\in S$ act by its given action on each summand,
	and each $x\in X$ by the constant map with value $\psi_2(x)$.
	Equivariance of $\psi_2$ gives the action law for a product $sx$.
	The other products satisfy the law by construction. On the clopen pieces
	the resulting action is jointly or separately continuous, respectively.
	Thus $\psi_1\sqcup\psi_2$ is the desired proper $P$-compactification.

	(2): If $P^{op}$ is compactifiable then $S^{op}$ being a
	subsemigroup of $P^{op}$ is also compactifiable. Moreover, by
	Theorem \ref{t:sem} there exists a system of right contractive
	pseudometrics on $P^{op}=(S \sqcup_{\pi} X)^{op}$. Such a system
	is clearly left contractive on $P$. It induces the desired system
	of
	$S$-contractive pseudometrics on $X$.

	Conversely, suppose that $S^{op}$ is compactifiable and the
	topology of $X$ is generated by a family $\Fcal_1:= \{d_i\}_{i \in
		I}$ of $S$-contractive pseudometrics. By the first assumption and
	Theorem \ref{t:sem} there exists a system $\Fcal_2:= \{\rho_j\}_{j
		\in J}$ of left contractive pseudometrics on $S$. One can suppose
	in addition that $d_i \leq 1$ and $\rho_j \leq 1$ for every $(i,j)
	\in I \times J$.

	Extend each $d_i$ to $P^2$ by zero on $S^2$ and one on mixed pairs.
	Similarly, extend each $\rho_j$ by zero on $X^2$ and one on mixed pairs.
	These extensions are pseudometrics since $d_i,\rho_j\le 1$. Adjoin the
	pseudometric $D$ which is zero within each summand and one on mixed pairs.
	This family generates the sum topology. Left translation by $s\in S$
	preserves both summands and contracts each pseudometric. Left translation
	by $x\in X$ is constant. Thus the family is right contractive on $P^{op}$,
	which is compactifiable by Theorem~\ref{t:sem}.
\end{proof}

\begin{examples} \label{ex:count}
The first three examples concern multiplication on the real line.
The last three show why the opposite semigroup occurs in
Theorem~\ref{t:sem}(4).
\ben
	\item
	{\it The action of $S=([0,1],\cdot)$ on $X=[0,\infty)$ by
	multiplication is not compactifiable.}
	Indeed, every $f\in\RUC_S(X)$ is constant. Since $tX=X$ for
	$0<t\leq 1$, right uniform continuity at $0$ gives
	\[
	\sup_{y\in X}|f(y)-f(0)|=\sup_{x\in X}|f(tx)-f(0)|
	\longrightarrow 0\qquad(t\downarrow 0).
	\]

	For any nontrivial normed space $V$, restrict the action of $\Theta(V)$
	on $V$ to the scalar contractions $tI$, $0\le t\le1$, and the ray
	$\{rv:r\ge0\}$ for a fixed $v\ne0$. This gives the action above.
	Hence the action $\Theta(V)\times V\to V$ is not compactifiable.

	\item
	{\it For each of the multiplicative monoids $S=[0,\infty)$ and
	$S=\R$ the universal dynamical compactification $S^{\mathrm{RUC}}$
	is a singleton.} Indeed, the same argument applies to the left
	regular action. Thus neither monoid is compactifiable.
	In particular, $(\R,\cdot)$ embeds as a topological semigroup
	neither in $\Theta(V)$ for any normed space $V$ nor in
	$C(I^\omega,I^\omega)$, by Proposition~\ref{c:inv} and
	Corollary~\ref{c:mon}(3), respectively. Here the identity map
	on $(\R,\cdot)$ is an involution.

	\item  {\it The universal right topological semigroup
		compactification $S \to S^{\textrm{RMC}}$ (see Definition \ref{d:coming1})  of $S:=([0,\infty),
		\cdot)$ is injective but not proper (that is, $\textrm{RMC}(S)$
		separates the points but does not determine the original
		topology). Hence $([0,\infty),\cdot)$ is not semi-compactifiable.}

	\sk Let $M$ be the additive topological monoid $\R \cup
	\{\theta\}$ where topologically $\theta$ is a point at $+\infty$
	and algebraically $\theta+x=x+\theta=\theta$ for every $x \in M$.
	In fact this semigroup $M$ is a copy of the multiplicative
	semigroup $([0,\infty), \cdot)$ via the topological isomorphism
	$\R \cup \{\theta\} \to [0,\infty), \ \a(\theta)=0, \a(x)=2^{-x}$
	for all $x\in\R$. Hindman and Milnes \cite[\S5, Theorems~5.6--5.7]{HM}
	describe the universal compactification of $M$ as a quotient of the
	$\mathrm{LMC}$-compactification of $(\R,+)$. Here their $\mathrm{LMC}$
	is our $\mathrm{RMC}$ (Definition~\ref{d:coming1}). The class collapsed to
	the image of $\theta$ misses $\R$ but meets the closure of $(-\infty,0]$.
	All other classes are singletons. Thus the map on $M$ is injective,
	yet every neighborhood of the image of $\theta$ meets the image of $(-\infty,0]$.
	This proves the failure of embedding at $\theta$.

	\item
	{\it Even for a compact zero-dimensional metrizable monoid acting on
	a discrete space the action need not be semi-compactifiable.}
	Let $C=\{0,1\}^{\N_0}$ with coordinatewise multiplication act
	continuously on the discrete space $\N_0=\N\cup\{0\}$ by
	$\pi(c,n)=c_n n$. Every basic neighborhood $U$ of the identity
	$\mathbf{1}$ leaves some coordinate $n>0$ unrestricted. Taking
	$c\in U$ with $c_n=0$ gives $0\in U\N$. Apply
	Remark~\ref{r:comp}(2) and Lemma~\ref{key} with $a=0$ and $F=\N$.

	\item
	{\it There exists a zero-dimensional locally compact semigroup
	$Q$ which is compactifiable while $Q^{op}$ is not even
	semi-compactifiable.}
	For the action in (4) put $P=C\sqcup_\pi\N_0$ and $Q=P^{op}$.
	By Lemma~\ref{l:constr}(1), $P$ is not semi-compactifiable.
	Since $C^{op}=C$ is compact and the discrete $0,1$ metric on
	$\N_0$ is $C$-contractive, Lemma~\ref{l:constr}(2) gives the
	compactifiability of $Q$.

	\item
	{\it For some Banach space $V$ the monoid $\Theta(V)$ is not
	semi-compactifiable.}
	Indeed, let $Q$ be as in (5). By Theorem~\ref{t:sem}(4), $Q^{op}$
	embeds as a topological subsemigroup of $\Theta(V)$ for some Banach
	space $V$. If $\Theta(V)$ were semi-compactifiable, so would be
	$Q^{op}$.

\een
\end{examples}

\section*{Notes to Chapter~\thechapter}

J.~de Vries~\cite{Vr-can75,Vr-loccom78} asked whether every topological group
is a V-group and proved that every locally compact group is a V-group.
For compact Lie groups see Palais~\cite[Corollary~1.5.5]{Palais} and for
compact groups S.~Antonyan and Yu.M.~Smirnov~\cite{AS}. In the metric fan example~\cite{Me-Ex88}
the compactification map is one-to-one but fails to be an embedding.
Doubling the fan forces two points to coalesce.

In his Prague lecture Yu.M.~Smirnov~\cite{Smirnov77} discussed three
basic directions in equivariant topology, namely dimension, extension
and embedding.
Yu.M.~Smirnov was one of my teachers in equivariant topology.
Two of his questions run through this chapter.
Smirnov asked whether one could force \emph{all} points to coalesce.
V.~Pestov~\cite{Pest-Smirnov} achieved this by iterating a rational
version of the doubled fan (Remark~\ref{r:PestSmirnov}).

In Smirnov's other question (Question~\ref{q:SmirnovQ}) it is the
\emph{acting group} $(\Q,+)$ that is prescribed. Theorem~\ref{t:LocPrecompMetr}
and Remark~\ref{r:LocPrecompExt} give a positive answer for paracompact
Hausdorff spaces. For arbitrary Tychonoff spaces, D.R.~MacIver,
with OpenAI Codex, reports a negative answer in \emph{Topology by
Example} (\href{https://github.com/DRMacIver/topology-by-example/blob/74cb5ac6900638f2768537546c6d4fc2ab7246ff/lean/TopologyByExample/OpenProblems/Resolved/MaskAction/Examples.lean\#L36-L45}{TBE-OP-0877}, December 2026).
For Polish groups the V-group problem has a complete answer
(Corollary~\ref{t:PolishV}). In our joint work with T.~Scarr~\cite{MeSc98}
we adapted a construction of I.~Tree~\cite{Tree} to pass from a failure of
weak $G$-normality to a failure of $G$-compactifiability.

I introduced quasiboundedness in~\cite{Me-EqComp84}. Later, in~\cite[p.~540]{Me-ec94},
I considered the class $\mathrm{Unif}^G$ of uniform $G$-spaces, that is,
quasibounded saturated systems with a continuous action. Quasiboundedness
plays a major role in the extension of actions to completions.
K.L.~Kozlov~\cite{Koz-Rectang12}
characterized boundedness, uniform equicontinuity and quasiboundedness
in terms of Isbell's (piecewise) semi-uniform products~\cite{Isb}.
His extension criteria give another proof of Theorem~\ref{t:bicompl-quasib}.
He also observed that the countably compact non-$G$-Tychonoff space
constructed by A.~Sokolovskaya~\cite{Sok} admits no Dieudonn\'e-complete
$G$-extension. For related results see
\cite{Kar-Koz,Koz-Chat05,Koz-Chat10,Koz-homog13,Koz-spectr13,Mart19}.

Jan van Mill has done much to popularize the theory of $G$-compactifications.
His results on the uniqueness of equivariant extensions and his questions
about transitive actions have been particularly influential.

One of van Mill's results reverses the usual problem. Given a compactum
$K$ and a dense subspace $D$, can we choose a transitive action on $D$
which makes $K$ its \emph{only} proper equivariant compactification?
For the Hilbert cube $K$ and any countable dense subset $D$, van Mill
\cite[Theorem~1.1 and \S4]{Mill09} obtained much more. For a suitable
transitive action of a Polish group on $D$, the cube is the unique
{\accent20 C}ech-complete equivariant extension in which $D$ is dense,
up to an equivariant homeomorphism fixing $D$ (see also
Question~\ref{q:Mill-0}).

How much does transitivity help? The space $D$ in van Mill's example
is homeomorphic to $\Q$. He asked whether every transitive action of a
Polish group on $\Q$ admits a proper equivariant compactification
\cite[Question~3.5]{Mill09}. Theorem~\ref{q:Furst-Sc} gives an action
of this kind for which even the greatest equivariant compactification
is a singleton. For the translation action of $\Q$ on itself the greatest
equivariant compactification is $u\R$ (Theorem~\ref{t:G/H} and
Lemma~\ref{l:facts}). It contains a copy of $\beta\N$, as one sees
by linear interpolation on the integers.

For actions on discrete spaces, B.V.~Sorin~\cite{SorinOlig25} related
oligomorphicity to total boundedness of the maximal equiuniformity
(see the discussion preceding Example~\ref{ex:discrete-orders}).
These actions also lead to compactifications of the groups themselves.
K.L.~Kozlov and B.V.~Sorin~\cite{KozlovSorinEllis} described proper Ellis
semigroup compactifications of full symmetric groups and of automorphism
groups of ultrahomogeneous chains with the permutation topology.
For the automorphism group of an ultrahomogeneous cyclically ordered set
with the permutation topology, G.B.~Sorin~\cite{SorinCirc26} described
three proper Ellis semigroup compactifications and their relation to
the Roelcke compactification.

\chapter{Factorization and approximation theorems for actions} \label{ch:factor-approx}

The first three sections of this chapter are based on my Ph.D. thesis \cite{Me-diss85} (in Russian). For the uniform and topological factorization results see \cite[\S2]{Me-sing89}.
We study equivariant generalizations of the factorization theorems of Marde{\accent20 s}i\'c, Pasynkov and Kulpa \cite{Mardesic60,Pasynkov68,Kulpa70,Kulpa73}.
This leads, in Section \ref{s:approx}, to equivariant generalization also of approximation theorems. That is, inverse limit presentation of group actions.
As well as we construct universal metric  $G$-spaces (equivariant Nagata theorem). We extend the inequality $\dim X/G \leq \dim X$ of Palais \cite{Palais}, where $G$ is a compact Lie group, from second countable $X$ to arbitrary Tychonoff $X$.

\textbf{In this chapter we mostly use covering uniformities} (Definition \ref{d:cov-unif}).

\sk
\section{Factorization of uniform \texorpdfstring{$G$}{G}-spaces}
\label{s:factoriz}

\begin{exer} \label{e:QuasibAndEquiunif}
	Let $G$ act on a set $X$ and let $\cU$ be a covering uniformity on $X$. Then
	\begin{enumerate}
		\item $\cU$ is quasibounded at $e$ if and only if
		\begin{equation} \label{ex:quasibCOVER}
			\forall P \in \cU \ \ \exists Q \in \cU \ \ \exists \ U \in N_e \ \ \ gQ \succ P \ \forall g \in U.
				\end{equation}
		\item $\cU$ is equiuniform if and only if for every $g_0\in G$ and $P\in\cU$ there exist $V\in N_{g_0}$ and $Q\in\cU$ such that $VQ\succ P$, where $VQ=\{VA:A\in Q\}$. See Definition~\ref{d:equiun}(3) and Exercise~\ref{e:easy}(6).
	\end{enumerate}
\end{exer}

\begin{lem} \label{l:FactLem1}
	Let $X$ be a $G$-space with a continuous point-finite quasibounded uniformity $\cU$. For every $P\in\cU$ there exist $Q\in\cU$ and $U\in N_e$ such that
	$$\forall A\in Q\ \ \exists W\in N_e\ \ \forall g\in U\quad \exists B\in P\quad gWA\subseteq B.$$
\end{lem}
\begin{proof}
	Let $P\in\cU$. By quasiboundedness choose $P_2\in\cU$ such that $gP_2\succ P$ near $e$, and then $D\in\cU$ such that $hD\succ P_2$ near $e$. Take a point-finite uniform cover $P_1$ refining a closed uniform refinement of $D$, so that $\bar P_1:=\{\bar B:B\in P_1\}\succ D$. Applying quasiboundedness to $P_1$, choose an open uniform cover $Q$ and a symmetric $U\in N_e$ small enough that
	\begin{equation}\label{eq:1intoLemma1}
	g_1Q\succ P_1,\qquad g_2\bar P_1\succ g_3P_2\succ P
	\quad(g_1,g_2,g_3\in U).
	\end{equation}
	Indeed, $U$ may be chosen so that $hD\succ P_2$ for all $h\in U^{-1}U$.

	Fix a nonempty $A\in Q$ and $a\in A$. By orbit continuity choose a symmetric open $V\in N_e$ with $V\subset U$ and $Va\subset A$. For $g\in V$ we have $a\in gA$ and $gA$ lies in one of the finitely many $B_1,\ldots,B_n\in P_1$ containing $a$. Thus $V$ is covered by the closed sets
	$M_k=\{g:gA\subset\bar B_k\}=\bigcap_{x\in A}\{g:gx\in\bar B_k\}$.
	Some $M_k\cap V$ has nonempty interior in $V$. Choose $h\in V$ and $W\in N_e$ with $hW\subset M_k\cap V$. Then $WA\subset h^{-1}\bar B_k$. Taking $g_2=h^{-1}$ and $g_3=e$ in \eqref{eq:1intoLemma1} gives $WA\subseteq C$ for some $C\in P_2$. Thus for every $g\in U$ the set $gWA$ lies in a member of $P$.
\end{proof}

\begin{cor} \label{c:B=QB}
	Let \((X,\tau)\) be a \(G\)-space and let \(\mathcal U\) be a totally bounded uniformity on \(X\) such that \(\operatorname{top}(\mathcal U)\subseteq\tau\).
 Then boundedness and quasiboundedness of the action with respect to $\U$ are equivalent.
\end{cor}
\begin{proof}
	Boundedness implies quasiboundedness by Lemma~\ref{l:BisQB}. Conversely, for $P\in\U$ apply Lemma~\ref{l:FactLem1} and take a finite subcover $A_1,\ldots,A_n$ of $Q$. For $W=\bigcap_{i=1}^n W_{A_i}$, each $Wx$ lies in a member of $P$. This gives boundedness at $e$, and using $Wg_0$ at $g_0$ gives boundedness throughout $G$.
\end{proof}

         \begin{lem} \cite{AP} \label{l:ukrupnenie}
         	Let $P$ and $P_1$ be coverings of $X$ such that $P_1 \succ P$. Then there exists an intermediate covering $P_2$ such that
         	$$
         	P_1 \succ P_2 \succ P, \ \ |P_2| \leq |P|, \ \ ord_x (P_2) \leq ord_x (P_1) \ \ \forall x \in X.
         	$$
         \end{lem}
\begin{proof}
	Assign each member of $P_1$ to a member of $P$ containing it.
	Unite the sets with the same assignment, omitting empty unions.
	At each $x$ distinct unions containing $x$ account for distinct
	members of $P_1$ containing $x$.
\end{proof}

         \begin{lem} \label{l:Kulpa} \cite{Kulpa70}
         	Let $P$ be a point-finite covering from a (not necessarily Hausdorff) uniformity $\cU$. Then there exists $Q \in \cU$ such that
         	$$
         	Q \succ_{*} P, \ \  |Q| \leq |P| \cdot \aleph_0.
         	$$
         	If $P$ is finite then $Q$ is also finite.
         \end{lem}

\begin{lem} \label{l:FactLemLC-G}
	Let $G$ be locally compact and let $\cU$ be a continuous point-finite quasibounded uniformity on a $G$-space $X$. For every $P\in\cU$ there exist $Q\in\cU$ and $U\in N_e$ satisfying the following conditions.
	\begin{itemize}
		\item [(a)] $gQ \succ_* P \ \forall g \in U$;
		\item [(b)] $|Q| \leq |P| \cdot \chi(G)$;
		\item [(c)] $ord(Q) \leq \dim(\cU) +1$;
		\item [(d)] $Q$ is point-finite.
	\end{itemize}
\end{lem}
\begin{proof}
	Put $\kappa=\max(\aleph_0,|P|)$. Apply Lemma~\ref{l:ukrupnenie} to a point-finite uniform refinement of $P$ to get a point-finite uniform refinement of size at most $|P|$. By Lemma~\ref{l:Kulpa} it has a uniform star-refinement $R$ with $|R|\leq\kappa$. In particular $R\succ_*P$. Lemma~\ref{l:FactLem1} applied to $R$ gives $Q'\in\cU$ and $U_0\in N_e$ such that
	\begin{equation}\label{eq:1factoriz}
	\forall A\in Q'\ \ \exists W\in N_e\ \ \forall g\in U_0\ \ \exists R_g\in R
	\quad gWA\subset R_g.
	\end{equation}
	Choose a compact identity neighborhood $B\subset U_0$. The group uniformity restricted to $B$ has a base of size at most $\chi(G)$. By compactness we may take a base $\{\omega_t:t\in T\}$ of finite relatively open covers of $B$, with $|T|\leq\chi(G)$.
	For each $\varphi\colon\omega_t\to R$ put
	$$S(\varphi)=\bigcup\{A\in Q': CA\subset\varphi(C)\text{ for every }C\in\omega_t\}.$$
	Let $\mathcal S$ consist of the nonempty sets $S(\varphi)$. For $A\in Q'$, take $W$ open as in \eqref{eq:1factoriz} and choose $\omega_t$ refining $\{B\cap gW:g\in B\}$. Each $CA$ then lies in some $\varphi(C)\in R$, so $A\subset S(\varphi)$. Hence $Q'\succ\mathcal S$ and $\mathcal S$ is uniform.
	For $g\in B$ and $\varphi\colon\omega_t\to R$, take $C\in\omega_t$ containing $g$. Then $gS(\varphi)\subset\varphi(C)$. Thus $g\mathcal S\succ R\succ_*P$. Since each $\omega_t$ is finite, $|\mathcal S|\leq\kappa\cdot\chi(G)=|P|\cdot\chi(G)$ for nonempty $P$.

	If $\dim(\cU)$ is finite, choose a uniform refinement of $\mathcal S$ of order at most $\dim(\cU)+1$. Otherwise choose a point-finite uniform refinement. By Lemma~\ref{l:ukrupnenie} there is an intermediate cover $Q$ of size at most $|\mathcal S|$ whose pointwise order does not exceed that of the refinement. This $Q$ and $U=B$ satisfy (a)--(d). The empty cover case is immediate.
\end{proof}

The following result is a crucial technical step for several results below.

\begin{thm} \label{t:Factoriz-key} Let $\cU$ be a continuous quasibounded and saturated uniformity on a $G$-space $X$ and let $\g\subset\cU$. Put $\tau=\max(\aleph_0,\sup_{P\in\g}|P|)$. There exists a uniformity $\widetilde{\cU}$ on $X$ with the following properties.
	\begin{itemize}

		\item [(a)] $\widetilde{\cU}$ is  quasibounded and saturated;
		\item [(b)] $\g \subset \widetilde{\cU} \subset \cU$;
		\item [(c)] $\dim (\widetilde{\cU}) \leq \dim(\cU)$;
		\item [(d)] $w(\widetilde{\cU})\leq\max(\aleph_0,|\g|)\cdot l^u(G)$;
		\item [(e)] If $G$ is locally compact and $\cU$ is point-finite, then $\widetilde{\cU}$ is point-finite and $l(\widetilde{\cU})\leq\tau\cdot\chi(G)$;
		\item [(f)] If $\cU$ is equiuniform and point-finite, then $\widetilde{\cU}$ is equiuniform and point-finite and $l(\widetilde{\cU})\leq\tau$.
	\end{itemize}
\end{thm}
\begin{proof}
	For (a)--(e) see also \cite[Theorem~2.5]{Me-sing89}. Start with $\g\cup\{\{X\}\}$. For each pair $P_\a,P_\beta$ in this family put $P=P_\a\wedge P_\beta$. Choose a uniform star-refinement of $P$ and apply quasiboundedness to it. This gives a uniform cover $P_{\a\beta}$ and a symmetric $V_{\a\beta}\in N_e$ such that $gP_{\a\beta}\succ_*P$ for $g\in V_{\a\beta}$. Refine $P_{\a\beta}$ to have order at most $\dim(\cU)+1$ when the dimension is finite. In case (e), Lemma~\ref{l:FactLemLC-G} gives these choices with $P_{\a\beta}$ point-finite and $|P_{\a\beta}|\leq |P|\cdot\chi(G)$.

	In case (f) we can take $|P_{\a\beta}|\leq\max(\aleph_0,|P|)$. As in the first step of Lemma~\ref{l:FactLemLC-G}, take $R\succ_*P$ of at most this size. By Exercise~\ref{e:QuasibAndEquiunif}(2), choose a symmetric $V\in N_e$ and $Q_1\in\cU$ with $VQ_1\succ R$. Refine $Q_1$ to the required order if $\dim(\cU)$ is finite, and to a point-finite uniform cover otherwise. For each $A\in Q_1$ choose one $R_A\in R$ with $VA\subset R_A$. Apply the grouping in Lemma~\ref{l:ukrupnenie} with this assignment $A\mapsto R_A$.
	The resulting $P_{\a\beta}$ has size at most $|R|$, retains the order bound and satisfies $VP_{\a\beta}\succ R\succ_*P$. Set $V_{\a\beta}=V$.

	For each pair choose $e\in M_{\a\beta}\subset G$ with $|M_{\a\beta}|\leq l^u(G)$ and $M_{\a\beta}V_{\a\beta}=G$. Let $\mathfrak B_1$ consist of the covers $sP_{\a\beta}$ with $s\in M_{\a\beta}$. They belong to $\cU$ by saturation. Repeat the construction for all pairs in $\bigcup_{i=1}^n\mathfrak B_i$ to form $\mathfrak B_{n+1}$. Then $\mathfrak B=\bigcup_{n\geq1}\mathfrak B_n$ star-refines pairs of its members and refines each initial cover. It is therefore a base of a uniformity $\widetilde{\cU}$ satisfying (b). Quasiboundedness follows from the choice of $V_{\a\beta}$ and $e\in M_{\a\beta}$.

	For saturation, fix $P_0\in\mathfrak B_n$ and $g_0\in G$. At the next stage take the pair $(P_0,P_0)$ and write $Q,V,M$ for its choices. Write $g_0=sh$ with $s\in M$, $h\in V$. Since $h^{-1}\in V$, $h^{-1}Q\succ P_0$ and hence $sQ\succ g_0P_0$. As $sQ\in\mathfrak B_{n+1}$, we get $g_0P_0\in\widetilde{\cU}$.

	Each stage has at most $\max(\aleph_0,|\g|)\cdot l^u(G)$ covers. Translation preserves their order and cardinality. The order bound gives (c), and counting the stages gives (d). In (e) and (f) the initial size bound $\tau$ and the bounds for each new pair give, inductively, point-finite basic covers of size at most $\tau\cdot\chi(G)$ and $\tau$, respectively. In (f) boundedness passes to the coarser uniformity, which is saturated by (a).
\end{proof}

Uniformities without a point-finite base were found independently by E.~V.~{\accent20 S}{\accent20 c}epin and J.~Pelant \cite{Pelant77}.

\begin{thm} \label{t:FactDiagr1}
	Let $\cU$ be a continuous saturated and quasibounded uniformity on a $G$-space $X$. For any $T_2$-uniform space $(Y,\xi)$ and any uniform map $f\colon (X,\cU)\to(Y,\xi)$ there exist a $T_2$-uniform space $(Z,\Theta)$ and uniform maps $f_1\colon X\to Z$, $f_2\colon Z\to Y$ with the following properties.
	\begin{itemize}
		\item [(a)] $Z$ is a $G$-space, $f_1$ is an onto $G$-map and $f= f_2 \circ f_1$;

		\begin{equation*}
			\xymatrix { X \ar[dr]_{f_1} \ar[r]^{f} & Y \\
				& Z \ar[u]_{f_2}}
		\end{equation*}

		\item [(b)] $(Z,\Theta)\in\Unif^G$;
		\item [(c)] $\dim (\Theta) \leq \dim(\cU), \ w(\Theta) \leq w(\xi) \cdot l^u(G)$;
		\item [(d)] If $G$ is locally compact and $\cU$ is point-finite then $l(\Theta) \leq l({\xi}) \cdot \chi(G)$  and  $\Theta$ is point-finite;
		\item [(e)] If $Y$ is a $G$-space and $f$ is a $G$-map then $f_2$ is a $G$-map;
		\item [(f)] If $\cU$ is point-finite and equiuniform, then $\Theta$ is point-finite and equiuniform and $l(\Theta)\leq l(\xi)$.
	\end{itemize}
\end{thm}
\begin{proof}
	By Lemma~\ref{l:propLind}, $\xi$ has a base $\mathcal B$ of size at most $w(\xi)$ with $|P|\leq l(\xi)$ for each $P\in\mathcal B$. Apply Theorem~\ref{t:Factoriz-key} to $\g=\{f^{-1}(P):P\in\mathcal B\}$. The resulting $\widetilde{\cU}$ makes $f$ uniform and has the bounds in (c) and (d).
	In case (f), $|f^{-1}(P)|\leq l(\xi)$ for every $P\in\mathcal B$,
	so Theorem~\ref{t:Factoriz-key}(f) gives a point-finite equiuniform
	$\widetilde{\cU}$ with $l(\widetilde{\cU})\leq l(\xi)$.
	Let $f_1\colon(X,\widetilde{\cU})\to(Z,\Theta)$ be the associated Hausdorff quotient. By Remark~\ref{l:KulpaAssUnif}, $f$ factors uniquely through a uniform map $f_2$, and passage to the quotient preserves uniform weight, Lindel\"of degree and dimension. In (d) and (f), take interiors of the point-finite basic covers in $top(\widetilde{\cU})$. These are uniform covers by unions of equivalence classes, so their images form a point-finite base of $\Theta$.
	Each translation descends to a uniform translation of $Z$, and quasiboundedness passes to the quotient by pulling back entourages. For $z=f_1(x)$ the orbit map $g\mapsto f_1(gx)$ is continuous. Exercise~\ref{l:q-cont} now gives joint continuity. In (f) boundedness descends by uniform continuity, equivariance and surjectivity of $f_1$. Together with saturation this gives equiuniformity. Finally, (e) follows from the surjectivity of $f_1$ and $f=f_2\circ f_1$.
\end{proof}

\begin{cor} \label{c:P-map}
	Let $(X,\cU)$ be a uniform space and $P\in\cU$. There exist a bounded metric space $(M,d)$, a uniform onto map $f\colon X\to M$ and an $\eps>0$ such that
	$f^{-1}(\{B_d(z,\eps):z\in M\})\succ P$.\footnote{Such a map is called a \textit{$P$-map}.}
	If $\cU$ is point-finite, one can also require $w(M)\leq\max(\aleph_0,|P|)$.
\end{cor}
\begin{proof}
	The first assertion is Remark~\ref{r:Weil}(4). For the weight bound apply Theorem~\ref{t:Factoriz-key}(d),(e) to the trivial group and $\g=\{P\}$. The associated Hausdorff quotient has a countable uniform base, hence a bounded generating metric. Since $P\in\widetilde{\cU}$, the quotient map is a $P$-map for this metric. The weight estimate follows from Remark~\ref{l:KulpaAssUnif} and Lemma~\ref{l:propLind}.
\end{proof}

For a Tychonoff space $X$ we use $\dim X=\dim\beta X$. Recall that a covering of $X$ is normal if it belongs to the greatest compatible uniformity $\cU_{max}$.

\begin{fact} \label{f:max-unif} \cite[pp.~124, 147]{Isb}
	The uniformity $\cU_{max}$ has a base of locally finite uniform coverings, and $\dim\cU_{max}=\dim X$.
\end{fact}

\begin{fact} \label{f:dim(M)} \cite[p.~120]{Isbell59}, \cite[p.~153]{Isb}
	For every metrizable space $M$, $\dim M$ is the minimum of $\dim\xi$ over all compatible metric uniformities $\xi$ on $M$. In particular, $\dim M\leq\dim\xi$ for each such $\xi$.
\end{fact}

In the following topological factorization and completion theorems the actions on $G$-spaces are jointly continuous.

\begin{thm} \label{t:Eq-normal-covering}
	Let $G$ be a locally compact separable metrizable group and $X$ be a Tychonoff $G$-space.
	For every \textbf{countable} normal covering $P$ of $X$ there exists an equivariant $P$-map into a separable (bounded) metric $G$-space $(Z,d)$ with $\dim Z \leq \dim X$.
\end{thm}
\begin{proof}
	By Corollary~\ref{c:P-map} and Fact~\ref{f:max-unif} take a uniform $P$-map $\varphi\colon(X,\cU_{max})\to(M,\xi)$ onto a separable bounded metric space with its metric uniformity. Theorem~\ref{c:LCqB} gives $(X,\cU_{max})\in\Unif^G$. Factor $\varphi=f_2\circ f_1$ by Theorem~\ref{t:FactDiagr1}. Since $w(\xi),l(\xi),l^u(G)$ and $\chi(G)$ are countable, $w(\Theta)$ and $l(\Theta)$ are countable. Thus $\Theta$ has a bounded generating metric $d$, and $Z$ has countable weight by Lemma~\ref{l:propLind}. Uniform continuity of $f_2$ gives $\delta>0$ such that $f_2$ sends each $\delta$-ball into a ball of the radius witnessing that $\varphi$ is a $P$-map. Hence $f_1$ is an equivariant $P$-map, and $\dim Z\leq\dim\Theta\leq\dim X$ by Fact~\ref{f:dim(M)}.
\end{proof}

\begin{exer} \label{ex:G-map}
	Let $X,Y,Z$ be $G$-spaces with $Y$ Hausdorff. Suppose the continuous
	maps $f_1\colon X\to Z$, $f_2\colon Z\to Y$ satisfy $\overline{f_1(X)}=Z$.
	If $f_1$ and $f_2\circ f_1$ are $G$-maps, show that $f_2$ is a $G$-map.
	The same holds for semigroup actions.
\end{exer}

\begin{thm} \label{t:Eq-Pas-Fact} (Equivariant generalization of Pasynkov's Factorization theorem)

	Let $G$ be a locally compact $\sigma$-compact group. For every continuous map $f\colon X\to M$ of a Tychonoff $G$-space onto a metric space there are continuous maps $f_1\colon X\to Z$ and $f_2\colon Z\to M$ with $f=f_2\circ f_1$, where $f_1$ is a $G$-map onto a metrizable $G$-space $Z$, $\dim Z\leq\dim X$ and $w(Z)\leq w(M)\cdot w(G)$.
\end{thm}
\begin{proof}
	Give $M$ its metric uniformity $\xi$. The map $f\colon(X,\cU_{max})\to(M,\xi)$ is uniform, and Theorem~\ref{c:LCqB} applies to $X$. In Theorem~\ref{t:FactDiagr1}, $\sigma$-compactness gives $l^u(G)=\aleph_0$, so the factor uniformity $\Theta$ is metrizable. Facts~\ref{f:max-unif} and~\ref{f:dim(M)} give $\dim Z\leq\dim\Theta\leq\dim X$. By Lemma~\ref{l:propLind} and Theorem~\ref{t:FactDiagr1}(d),
	$w(Z)\leq w(\Theta)\cdot l(\Theta)\leq w(M)\cdot\chi(G)\leq w(M)\cdot w(G)$.
\end{proof}

\begin{thm} \label{t:Eq-Mardes-Fact} \label{r:G-maps}
	(Equivariant generalization of Marde{\accent20 s}i\'c's factorization theorem)

	Let $G$ be a topological group. For every continuous map $f\colon X\to Y$ of a compact $G$-space $X$ onto a compact space $Y$ there are continuous maps $f_1\colon X\to Z$ and $f_2\colon Z\to Y$ such that $f=f_2\circ f_1$, where $f_1$ is a $G$-map onto a compact $G$-space $Z$, $\dim Z\leq\dim X$ and $w(Z)\leq w(Y)\cdot l^u(G)$. If $Y$ is a $G$-space and $f$ is equivariant, then so is $f_2$.
\end{thm}
\begin{proof}
	Apply Theorem~\ref{t:FactDiagr1} to the unique compatible uniformities on $X$ and $Y$. The jointly continuous action on compact $X$ is equiuniform by Exercise~\ref{e:easy}(3). The Hausdorff factor $Z=f_1(X)$ is compact. On compacta the uniform weight and dimension agree with their topological counterparts. For the last assertion apply Exercise~\ref{ex:G-map}.
\end{proof}

\begin{remark} \label{r:Sklyarenko}
	Sklyarenko~\cite{Sklyarenko58} proved that every finite-dimensional
	normal space has a compactification of the same weight and dimension.
	For the equivariant compactification in Theorem~\ref{t:G-Sklyarenko}(2)
	see~\cite[Theorem~2.13]{Me-sing89}.
\end{remark}

\begin{samepage}
\begin{thm} \label{t:G-Sklyarenko} (Equivariant generalization of Sklyarenko's theorem)
	Let $G$ be a topological group.
	\begin{enumerate}
		\item Let $f_1\colon X\to Y_1$ and $f_2\colon X\to Y_2$ be proper $G$-compactifications with $f_1$ majoring $f_2$. There is an intermediate proper $G$-compactification $f_3\colon X\to Y_3$ with $w(Y_3)\leq w(Y_2)\cdot l^u(G)$ and $\dim Y_3\leq\dim Y_1$.
		\item Every $G$-Tychonoff space $X$ has a proper $G$-compactification $X\to cX$ with $w(cX)\leq w(X)\cdot l^u(G)$ and $\dim cX\leq\dim\beta_G X$.
	\end{enumerate}
\end{thm}
\end{samepage}
\begin{proof}
	(1) Let $p\colon Y_1\to Y_2$ satisfy $pf_1=f_2$. It is equivariant by Exercise~\ref{ex:G-map}. Factor $p=ba$ by Theorem~\ref{t:Eq-Mardes-Fact}, with $a\colon Y_1\to Y_3$ onto. Then $f_3=af_1$ has dense image and is an embedding because $bf_3=f_2$ is an embedding. The factorization gives both bounds.

	(2) Embed $K=\beta_G X$ in a cube and identify $X$ with its image. Put $\kappa=w(X)$. Each member of a base of size $\kappa$ for $X$ is covered by traces on $X$ of basic cylinders, with each trace contained in that member. At most $\kappa$ traces suffice for each, since every subspace of $X$ has Lindel\"of degree at most $\kappa$. The coordinates used in these cylinders give a projection $p$ which embeds $X$ and satisfies $w(p(K))\leq\kappa$. Apply Theorem~\ref{t:Eq-Mardes-Fact} to $p\colon K\to p(K)$. The first factor still embeds $X$ with dense image, and its compact target has the asserted weight and dimension.
\end{proof}

\begin{remark} \label{r:VrExt}
	Let $N$ be the kernel of the action. For locally compact $G$, de Vries \cite[Theorem~2]{Vr-LinComp82} obtained a proper $G$-compactification of weight at most $w(X)\cdot l(G/N)$. For a group with an identity neighborhood acting equicontinuously for a compatible uniformity, he also gives the bound $w(X)\cdot d(G/N)$. For locally compact $G$ one has $l^u(G)=l(G)$, since at most $l^u(G)$ translates of a compact identity neighborhood cover $G$. Theorem~\ref{t:G-Sklyarenko}(2) gives the uniform Lindel\"of bound for arbitrary $G$ and controls the dimension at the same time.
\end{remark}

  \sk
 \subsection{More results about equivariant completions}
 \sk

By the Kat{\accent20 e}tov--Morita theorem every metrizable space $X$ admits a compatible metric whose completion preserves both $\dim X$ and $w(X)$. For actions of locally compact $\sigma$-compact groups the equivariant version is Theorem~\ref{t:Eq-Kateov-Morita} below, proved in \cite[Theorem~3.8]{Me-ec94}.

Recall from the Notes to Chapter~\ref{s:fun} that in J.~van Mill's
example~\cite[Theorem~1.1 and \S4]{Mill09} the Hilbert cube is the unique
equivariant metric completion of $\Q$ for a transitive action of a Polish
group $H$, up to an equivariant homeomorphism fixing $\Q$. This uniqueness
concerns the extension. The compatible metric need not be unique.
Here $\dim H\leq1$. If $\dim H=0$, the group $\mathbb R\times H$, with $\mathbb R$ acting trivially, gives a one-dimensional example. This answers \cite[Question~2.10]{Me-opit07} in the negative.

 \begin{question} \label{q:Mill-0}\openquestionindex{q:Mill-0}{the Hilbert cube as unique $G$-completion of $\Q$ for zero-dimensional Polish $G$ (van Mill)} (J. van Mill \cite[Question~4.1]{Mill09})
 	Is there a zero-dimensional Polish group $G$ acting transitively on $\Q$
 	such that the Hilbert cube is its unique $G$-completion?
 \end{question}

 \sk
\begin{thm}[Equivariant generalization of the Kat{\accent20 e}tov--Morita theorem]\label{t:Eq-Kateov-Morita}
	Let $G$ be a locally compact $\sigma$-compact group and let $X$ be a metrizable $G$-space. There is a compatible metric $d$ on $X$ such that, writing $(\widehat X,\widehat d)$ for its completion, the following hold.
	\begin{itemize}
		\item [(a)] Each $g$-translation of $X$ is $d$-uniformly continuous.
		\item [(b)] The induced action on $\widehat X$ is jointly continuous and $(\widehat X,u(\widehat d))\in\Unif^G$.
		\item [(c)] $\dim\widehat X=\dim X$ and $w(\widehat X)=w(X)$.
	\end{itemize}
\end{thm}
\begin{proof}
	Let $\xi$ be any compatible metric uniformity on $X$. By Theorem~\ref{c:LCqB}, $(X,\cU_{max})\in\Unif^G$. Factor the identity $(X,\cU_{max})\to(X,\xi)$ by Theorem~\ref{t:FactDiagr1}. The first map is onto and its composite with the second is the identity, so it is bijective. Transport the factor uniformity $\Theta$ to $X$ by this bijection. Then $\xi\subseteq\Theta\subseteq\cU_{max}$, so $\Theta$ is compatible, $(X,\Theta)\in\Unif^G$ and $\dim\Theta\leq\dim\cU_{max}=\dim X$ by Fact~\ref{f:max-unif}.
	Since $l^u(G)=\aleph_0$, $\Theta$ has countable weight. A metric $d$ generating $\Theta$ satisfies (a). Theorem~\ref{t:bicompl-quasib}, restricted to $G$, gives (b).
	Completion preserves uniform dimension \cite[p.~78]{Isb}. By Fact~\ref{f:dim(M)} and monotonicity of covering dimension for subspaces of metric spaces,
	$$\dim\widehat X\leq\dim\widehat\Theta=\dim\Theta\leq\dim X\leq\dim\widehat X.$$
	Finally, $X$ and its completion have the same density and hence the same weight.
\end{proof}

Part (a) is due to de Groot \cite{Groot}. For the relation of (b) to the theorem of J.~de Vries~\cite[Theorem~4.7]{Vr-univ75}, see \cite[Remark~3.9]{Me-ec94}.

 \begin{defin} \label{d:weakly-metriz}
	Let $G$ act continuously on $X$. Following \cite[Definition~3.10]{Me-ec94}, call $X$ \textit{weakly $G$-metrizable}\index[t]{weakly $G$-metrizable space} if it admits a compatible metrizable uniformity for which every $g$-translation is uniform. Call $X$ \textit{$G$-metrizable}\index[t]{G-metrizable space@$G$-metrizable space} if it admits a compatible metrizable uniformity $\U$ with $(X,\U)\in\Unif^G$.
 \end{defin}

Without local compactness the $\Unif^G$ conclusion of Theorem~\ref{t:Eq-Kateov-Morita}(b) can fail even for a countable group (Exercise~\ref{exer:essent-J}(2)). Without $\sigma$-compactness even (a) can fail for a locally compact group (Example~\ref{ex:Groot}).

 \begin{exer} \label{exer:essent-J} \
 	\begin{enumerate}
 		\item The Polish $G$-space $J(\aleph_0)$ (hedgehog)
 		from Theorem \ref{t:notGTych} is not weakly $G$-metrizable.
 		\item Let $H$ be a countable dense subgroup of $G$ from (1). Then the $H$-space $J(\aleph_0)$ is weakly $H$-metrizable but not $H$-metrizable.
 	\end{enumerate}
 \end{exer}

 \begin{example} \label{ex:Groot}
	Let $G_d=\Homeo(\Q)$ have the discrete topology and act on $\Q$ by evaluation. Then $\Q$ is not weakly $G_d$-metrizable \cite[Example~3.12]{Me-ec94}. For metric compactifications, de Groot and McDowell \cite[Example~2.10]{deGrootMcDowell60} proved that some self-homeomorphism of $\Q$ fails to extend to any given such compactification.

	To see the assertion for an arbitrary compatible metric $d$, choose nonempty clopen sets $C,D\subset\Q$ at positive $d$-distance, inside two sufficiently small balls about distinct points. Since $C$ is homeomorphic to $\Q$, it admits no compatible complete metric. Take a $d$-Cauchy sequence of distinct points in $C$ without a limit there. Its even and odd terms form disjoint closed sets in $C$. By strong zero-dimensionality a clopen $A\subset C$ contains the odd terms and misses the even ones. Both $A$ and $D$ are homeomorphic to $\Q$. Interchange them by a homeomorphism of $\Q$ fixing their complement. The even terms stay in $C$, while the odd terms move to $D$, so the image sequence is not Cauchy. Thus this translation is not $d$-uniformly continuous. The uncountable discrete group $G_d$ is locally compact and is not $\sigma$-compact.
 \end{example}

\sk
\section{Equivariant approximations and universal actions}
\label{s:approx}
\sk
In this section the acting groups are Hausdorff and actions are jointly continuous unless otherwise indicated.

\begin{thm} [Equivariant generalization of Nagata's universal space theorem]\label{t:Eq-Nagata} \cite{Me-sing89}

	\nt
	Let $G$ be a locally compact $\sigma$-compact group of weight $w(G) \leq \tau$. For every integer $n \geq 0$, in the class of metrizable $G$-spaces of dimension $\leq n$ and weight $\leq \tau$, there exists a universal $G$-space $M_{\tau, n}$.
\end{thm}
\begin{proof} As in \cite[Theorem~2.15]{Me-sing89}, we follow the method of
	B.~Pasynkov \cite{Pasynkov68}, using the equivariant factorization
	of Theorem~\ref{t:Eq-Pas-Fact}.

	Let $D=\bigsqcup_{i\in I}X_i$ be the topological sum of one representative
	of each $G$-homeomorphism class under consideration, with the natural
	$G$-action. Then $\dim D\leq n$. Embed each $X_i$ into a common
	metrizable space of weight $\tau$, for instance the countable power of
	the metric hedgehog with $\tau$ spines. These embeddings define a
	continuous map $f\colon D\to Y$ onto their union.

	By Theorem~\ref{t:Eq-Pas-Fact}, write $f=q\circ p$, where $p\colon D\to M$
	is a $G$-map onto a metrizable $G$-space, $\dim M\leq\dim D\leq n$ and
	$w(M)\leq w(Y)w(G)\leq\tau$. Since $q\circ p$ embeds each $X_i$,
	so does $p$. Thus $M$ is the required universal $G$-space.
\end{proof}

By Theorem~\ref{t:Eq-Kateov-Morita}, $M_{\tau,n}$ may be chosen completely metrizable, since it has an equivariant metrizable completion of the same weight and dimension.

\begin{thm} \label{t:countG}
	Let $G$ be a countable discrete group. For every integer $n\geq0$
	there exists a compact metrizable $G$-space $K_n$ of dimension $n$
	into which every separable metrizable $G$-space of dimension at most $n$
	embeds equivariantly.
\end{thm}
\begin{proof}
	Put $M=M_{\aleph_0,n}$ as in Theorem~\ref{t:Eq-Nagata}. Theorem~\ref{t:G-Sklyarenko}(2) gives a $G$-compactification $M\hookrightarrow K_n$ of countable weight, hence metrizable, with $\dim K_n\leq\dim\beta_G M$.
	Since $G$ is discrete, $\beta_G M=\beta M$. By normality, $\dim\beta M=\dim M\leq n$.
	Every separable metrizable $G$-space of dimension $\leq n$ embeds equivariantly in $M$ and hence in $K_n$.
	In particular, the cube $I^n$ with the trivial action embeds as a closed subspace of $K_n$, so $\dim K_n=n$.
\end{proof}

\begin{lem} \label{l:Kulpa-inverse}\label{l:G-modific-Kulpa-inverse} \cite{Kulpa73}
	Let $\cU$ be a Hausdorff uniformity on $X$. Suppose $M$ is a family of uniformities contained in $\cU$, directed by inclusion, and $\bigcup M$ is a base of $\cU$.
	For $\a\in M$ let $q_\a\colon X\to X_\a$ be the associated Hausdorff quotient (Remark~\ref{l:KulpaAssUnif}).
	For $\beta\subseteq\a$ the natural maps $p^\a_\beta\colon X_\a\to X_\beta$ form an inverse system of uniform spaces, and the diagonal map $X\to\underleftarrow{\lim}\,X_\a$ is a dense uniform embedding.

	Suppose in addition that $G$ acts on $X$ and each $\a\in M$ is quasibounded
	and saturated, with continuous orbit maps $G\to(X,\a)$.
	Then the Hausdorff quotients $X_\a$ and the bonding maps form an inverse system in $\Unif^G$, and the diagonal embedding is equivariant~\cite[Lemma~2.17]{Me-sing89}.
\end{lem}
\begin{proof}
	The pullbacks of the quotient uniformities generate $\cU$, which separates points. Hence the diagonal map is a uniform embedding.
	To see density, take a point of the limit and finitely many coordinates. Choose an upper bound $\a$ for their indices and lift its $\a$-coordinate to $X$ by $q_\a$. The lift agrees with the given point in all the specified coordinates.

	Saturation preserves the equivalence relation defining $X_\a$, so the action descends and the bonding maps are equivariant.
	The images of entourages under $q_\a\times q_\a$ form a base of the quotient uniformity. Thus saturation and quasiboundedness pass to $X_\a$.
	Its orbit maps are continuous by composition with $q_\a$, and Exercise~\ref{l:q-cont} gives joint continuity.
\end{proof}

\begin{exer} \label{ex:finite-limit}
	Give $X=\bigoplus_{j\geq1}\Z/2\Z$ the uniformity induced by the product
	and let $G=X$ act by translations. Take as factors the projections
	onto the first $m$ coordinates. Identify the inverse limit and describe
	the image of $X$. Show that in Lemma~\ref{l:Kulpa-inverse} completeness
	of $(X,\cU)$ implies surjectivity of the diagonal embedding.
\end{exer}

\begin{thm} \label{t:appr-metr} \cite[Theorem~2.18]{Me-sing89}
	Let $(X,\cU)\in\Unif^G$ and $l^u(G)\leq\aleph_0$. Then $X$ admits a dense uniform $G$-embedding into the inverse limit of metrizable uniform $G$-spaces $(X_\a,\cU_\a)\in\Unif^G$, where
	$\dim X_\a\leq\dim\cU_\a\leq\dim\cU$.
	The index set $M$ can be chosen with $|M|\leq w(\cU)$.
	If $(X,\cU)$ is complete, the embedding is onto.
\end{thm}
\begin{proof}
	Choose a base $\mathcal B$ of $\cU$ of cardinality $w(\cU)$. For each $P\in\mathcal B$ apply Theorem~\ref{t:Factoriz-key} to $\{P\}$.
	This gives a countably based quasibounded and saturated uniformity $\a\subseteq\cU$ containing $P$, with $\dim\a\leq\dim\cU$.
	For each pair of uniformities chosen so far, apply the same theorem to the union of their countable bases. The resulting uniformity contains both and satisfies the same bounds.
	Repeating this step countably many times gives a directed family $M$ with $|M|\leq w(\cU)$ and $\mathcal B\subseteq\bigcup M$.

	The orbit maps remain continuous for every $\a\in M$. Lemma~\ref{l:Kulpa-inverse} gives the required embedding.
	The Hausdorff quotient uniformity $\cU_\a$ is countably based, hence metrizable, and $\dim\cU_\a=\dim\a$ by Remark~\ref{l:KulpaAssUnif}.
	Now $\dim X_\a\leq\dim\cU_\a$ by Fact~\ref{f:dim(M)}. For the last assertion see Exercise~\ref{ex:finite-limit}.
\end{proof}

\begin{thm}[Equivariant generalization of Marde{\accent20 s}i\'c's approximation theorem]\label{t:Eq-Mardesic-appr}

	\nt
	Let $G$ be a topological group with $l^u(G) = \aleph_0$. Every compact $G$-space $X$ is the inverse limit of an inverse $G$-system consisting of compact metrizable $G$-spaces of dimension $\leq \dim X$.
\end{thm}
\begin{proof}
	The unique compatible uniformity on $X$ is an equiuniformity and has dimension $\dim X$.
	Apply Theorem~\ref{t:appr-metr}. Each coordinate space is compact as an image of $X$, and the image of $X$ in the Hausdorff inverse limit is both dense and compact, hence is the whole limit. See also \cite[Theorem~2.19]{Me-sing89}.
\end{proof}

For a {\accent20 C}ech-complete group $G$, separate continuity on compact $X$ suffices here by Remark~\ref{r:comp}(1).

\begin{thm}[Equivariant generalization of Pasynkov's approximation theorem]\label{t:Eq-Pasynkov-appr}

	\nt
	Let $G$ be a locally compact $\sigma$-compact group. Every Tychonoff $G$-space $X$ is densely $G$-embedded into the inverse limit of an inverse $G$-system consisting of metrizable $G$-spaces of dimension $\leq \dim X$.
\end{thm}
\begin{proof}
	By Theorem~\ref{c:LCqB}, $(X,\cU_{max})\in\Unif^G$, and $\dim\cU_{max}=\dim X$ by Fact~\ref{f:max-unif}.
	Since $G$ is $\sigma$-compact, $l^u(G)\leq\aleph_0$. Theorem~\ref{t:appr-metr} gives the dense $G$-embedding and the dimension bound. See also \cite[Theorem~2.20]{Me-sing89}.
\end{proof}

\begin{example} \label{ex::counterex-approx}\label{r:counterex-approx}
	Theorems~\ref{t:appr-metr} and~\ref{t:Eq-Mardesic-appr} can fail without the bound on $l^u(G)$, and Theorem~\ref{t:Eq-Pasynkov-appr} can fail without $\sigma$-compactness, even for a discrete group.
	Let $G=\R_d$ and let $X=\beta\R$ be the Stone--{\accent20 C}ech compactification of the usual real line. Translations extend to a continuous $G$-action on $X$ \cite[Example~2.21]{Me-sing89}.
	For any $G$-map $p$ from $X$ to a metrizable $G$-space, put $K=p(X)$. The usual group $\R$ acts on $K$ by homeomorphisms, which are uniformly continuous by compactness.
	For each $x\in\R$ the orbit map $t\mapsto p(t+x)$ is continuous, and $p(\R)$ is dense in $K$. By Theorem~\ref{t:myBaire}, the action of $\R$ on $K$ is jointly continuous.
	If such maps gave an embedding into a product, the action of $\R$ on $X$ would therefore be jointly continuous, contrary to Example~\ref{ex:beta}.
\end{example}

\begin{example} \label{ex:Baire-essent}
The Baire hypothesis in Theorem~\ref{t:myBaire} is essential. Let $G=(\Q,+)$ act on $X=\Q$ by translations, with the usual topology.
For $r\in\Q$ put $f_r(x)=\mathbf 1_{\{x<\sqrt{2}+r\}}$.
These clopen cuts have dense endpoints, so $x\mapsto(f_r(x))_{r\in\Q}$ embeds $X$ into $\{0,1\}^{\Q}$.
Translations permute the coordinates, giving a metrizable zero-dimensional $G_d$-compactification by taking the closure.
For every $0\ne t\in\Q$ one has $\sup_x|f_0(x+t)-f_0(x)|=1$.
Thus $f_0\notin\RUC_G(X)$, and the extended action is not jointly continuous for the usual topology on $G$.
Indeed, a rational sequence $x_k\uparrow\sqrt{2}$ converges in the compactification to a point $z$ with $z_0=1$, whereas $(t\cdot z)_0=0$ for every positive rational $t$. Thus the orbit map at $z$ is discontinuous.
\end{example}

 \sk
 \subsection{Universal actions and (semi)groups}
 \sk

  Denote by $U$ the monoid $C(I^{\omega},I^{\omega})$ with the compact-open topology (equivalently, the topology of uniform convergence),
  where $I=[0,1]$. Theorem~\ref{t:sem}
 implies that $U$ is compactifiable. It contains the subgroup
 $\Homeo(I^{\omega})$ of all selfhomeomorphisms of the Hilbert cube
 $I^{\omega}$. By \cite[Theorem~2.5]{Me-FreeTGr96} the group action $\Homeo(I^{\omega})
 \times I^{\omega} \to I^{\omega}$ is universal for all second
 countable compactifiable $G$-spaces $X$ with a second countable
 acting group $G$. This extends to
  semigroup actions. Here compactifiability means that the $S$-space embeds equivariantly in a compact $S$-space with jointly continuous action (Definition~\ref{d:comp}).

  \begin{thm} \label{t:unflows} (Equivariantly universal action, \cite[Theorem~5.1]{Me-cs07})
 	Let $S$ be a compactifiable second countable semigroup. Then every
	compactifiable second countable $S$-space $X$ embeds equivariantly in
 	$(U, I^{\omega})$. That is, there exists an equivariant representation $(h,\a)\colon
 	(S,X) \rightrightarrows (U, I^{\omega})$ such that $h\colon  S
 	\hookrightarrow U$ is an embedding of topological semigroups and
 	$\a\colon  X \hookrightarrow I^{\omega}$ is a topological embedding.
 \end{thm}
 \begin{proof}
	Put $Z=X\sqcup S^1$, with left multiplication on $S^1$. This second countable $S$-space is compactifiable. If an isolated identity $e$ was adjoined, extend a proper $S$-compactification of $S$ by the isolated point $e$, setting $se=s$.
	Take the disjoint sum with a proper $S$-compactification of $X$.
	By Corollary~\ref{c:representability} and second countability, a countable family in $\RUC_S(Z)$ separates points and generates the topology of $Z$.
	The closed unital algebra $\Acal\subseteq\RUC_S(Z)$ generated by its $S^1$-translates is separable,
	since each orbit map $s\mapsto fs$ is norm continuous and $S^1$ is separable.

	The evaluation map $\alpha\colon Z\hookrightarrow B_{\Acal^*}$ is an embedding for the weak-star topology.
	The adjoints of the translations on $\Acal$ give a continuous homomorphism $h\colon S\to C(B_{\Acal^*},B_{\Acal^*})$
	by Lemma~\ref{l:opp}. Since $h(s)\alpha(e)=\alpha(s)$, evaluation at $\alpha(e)$ recovers the topology of $S$.
	For a monoid this representation preserves the identity.

	Let $S$ act trivially on $I^\omega$. The product $B_{\Acal^*}\times I^\omega$ is an infinite-dimensional compact metrizable convex set,
	hence is homeomorphic to $I^\omega$ by Keller's theorem (use a countable dense set in $\Acal$ to realize the ball as a convex subset of $\R^\N$).
	The product action and $x\mapsto(\alpha(x),0)$ give the required embeddings.
 \end{proof}

\begin{cor} \label{usem}\label{c:Uspenskij-group} \leavevmode
	\ben
	\item The monoid $U=C(I^\omega,I^\omega)$ is universal in the class of
	separable metrizable compactifiable semigroups~\cite[Theorem~5.2]{Me-cs07}.
	\item (V.~Uspenskij~\cite{Usp-86}) The group $H(I^\omega)$ is universal
	in the class of separable metrizable topological groups.
	\een
\end{cor}
\begin{proof}
	Apply Theorem~\ref{t:unflows} to the one-point space.
	Every topological group is compactifiable by Corollary~\ref{c:Brook}.
	For a group the representation in the proof preserves the identity,
	so $h(g^{-1})$ is the inverse of $h(g)$. Thus the embedding takes
	values in $H(I^\omega)$ with the compact-open topology.
\end{proof}

  \begin{thm} \label{t:bigCubes} \cite[Theorem~2.7]{Me-FreeTGr96}
 	Let $G$ be a topological group such that $l^u(G)=\aleph_0$. Then for every $G$-Tychonoff space $X$ there exists an equivariant embedding
 	$$(h,\a)\colon
 	(G,X) \rightrightarrows (H(I^{\tau}), I^{\tau}),$$
 	where $\tau \leq w(X) \cdot w(G)$.
 \end{thm}
 \begin{proof}
	Put $\kappa=w(X)w(G)$. By Lemma~\ref{l:t-exact} and its construction, we may replace $X$ by a compact $G$-space of weight $\kappa$ on which the action is faithful and t-exact.
	By Theorem~\ref{t:Eq-Mardesic-appr}, $X$ is the inverse limit of compact metrizable $G$-spaces $X_i$, $i\in M$.
	The cardinal bound in Theorem~\ref{t:appr-metr} gives $|M|\leq\kappa$.

	Let $f_i\colon X\to X_i$ be the projections. Joint continuity of the coordinate action gives a continuous homomorphism $\varphi_i\colon G\to H(X_i)$ for the compact-open topology.
	Each $G_i=\varphi_i(G)$ is second countable in the subspace topology of $H(X_i)$.
	Writing $Q=I^\omega$, apply \cite[Theorem~2.5]{Me-FreeTGr96} to obtain equivariant embeddings
	$(h_i,\alpha_i)\colon(G_i,X_i)\rightrightarrows(H(Q),Q)$.
	The diagonal maps $\alpha=(\alpha_i f_i)_{i\in M}$ and $h=(h_i\varphi_i)_{i\in M}$ are equivariant.
	The map $\alpha$ is an embedding by the inverse limit topology, and faithfulness on $X$ gives injectivity of $h$.
	The topology pulled back from $H(Q)^M$ makes the action on $\alpha(X)$ continuous, so t-exactness makes $h$ a topological embedding.
	The coordinatewise action gives a continuous homomorphism $j\colon H(Q)^M\to H(Q^M)$, since it is jointly continuous and $Q^M$ is compact.
	For each $i$ fix a section $s_i\colon Q\to Q^M$ of the projection $\pi_i$ by holding the other coordinates constant.
	Then $u_i=\pi_i\circ j(u)\circ s_i$ depends continuously on $j(u)$ in the compact-open topology. Hence $j$ is an embedding.
	Finally, $Q^M\cong I^\tau$ for $\tau=\max\{\aleph_0,|M|\}\leq\kappa$.
 \end{proof}

Recall also the following

\begin{fact} \label{f:Antonyan-deVries}
\emph{(Antonyan and de Vries \cite{AV})}
Let $G$ be a locally compact $\sigma$-compact group and let $\tau\geq w(G)$ be an infinite cardinal.
There is a continuous action of $G$ on $I^\tau$ such that every Tychonoff $G$-space of weight $\leq\tau$ embeds equivariantly in $I^\tau$.
\end{fact}

The bound on $w(G)$ cannot be omitted in general. For $G=(\mathbb Z/2\mathbb Z)^\lambda$ with $\lambda>\tau$, each coordinate projection defines a two-point $G$-space.
A universal Hausdorff $G$-space $Y$ for these actions would be faithful. If $w(Y)\leq\tau$, evaluation on a dense set $D\subseteq Y$ of size $\leq\tau$ would embed the compact group $G$ into $Y^D$, contradicting $w(G)=\lambda$.

For every Hausdorff group $G$, Vlasov~\cite{Vl} constructs a compact $G$-space $B$ such that every $G$-Tychonoff space of weight $\tau$ embeds equivariantly in $B^\tau$.
Here $w(B)\leq\chi(G)^{\aleph_0}w(G)$, and $w(B)=w(G)$ when $G$ is locally precompact.

For equivariant embeddings of actions of $\omega$-bounded groups and for universal proper actions of Lie groups, see Antonyan~\cite{Ant-emb,Ant-prop}, respectively.

\begin{question}\label{q:univTTG}\openquestionindex{q:univTTG}{universal transformation groups and the abelian case}
	\cite[Question~4.6]{Me-opit07} Let $\tau$ be an uncountable cardinal. Consider the class of transformation groups $(G,X)$ with $X$ $G$-Tychonoff and $\max\{w(G),w(X)\}\leq\tau$.
	\begin{enumerate}
		\item Does this class contain a pair $(G_u,X_u)$ such that every $(G,X)$ in the class admits topological embeddings $h\colon G\hookrightarrow G_u$ and $\a\colon X\hookrightarrow X_u$, where $h$ is a homomorphism and $\a(gx)=h(g)\a(x)$?
		\item Does such a pair exist in the class with abelian acting groups, with $G_u$ also abelian?
	\end{enumerate}
\end{question}

For abelian groups alone, Shkarin~\cite[Theorem~5]{Shkarin99} gives a universal group of weight $\tau$ whenever $2^\lambda\leq\tau$ for every cardinal $\lambda<\tau$.
Applying Question~\ref{q:univTTG}(1) to the one-point actions $(G,\{*\})$ shows that a positive answer at $\tau$ would give a universal topological group of that weight.

\begin{question}[Uspenskij {\cite[Question~2]{Usp-Ury90}}]\label{q:univGr}\openquestionindex{q:univGr}{universal groups of uncountable weight (Uspenskij)}
	Does there exist, for every infinite cardinal $\tau$, a Hausdorff topological group of weight $\tau$ into which every Hausdorff topological group of weight $\leq\tau$ embeds as a topological subgroup?
\end{question}

The countable case follows from Uspenskij~\cite{Usp-86}. The general question for uncountable weights remains open \cite{Usp-sub,Mill26}.
Under the Continuum Hypothesis, van Mill~\cite[Theorem~1.2]{Mill26} obtains a universal $P$-group for $P$-groups of weight at most $\mathfrak c$.

For universal Borel actions of a fixed Polish group see Becker and Kechris~\cite[\S2.6]{BK}.
For universal $G$-spaces and related questions see Iliadis~\cite[Chapter~7 and \S10.8]{Il}.

\sk
\section{Orbit spaces and dimension. Palais' theorem revisited} \label{s:orbit-dim}
\sk

Let $X$ be a Tychonoff $G$-space and let $q\colon X\to X/G$ be the orbit map,
where $X/G=\{Gx:x\in X\}$ has the quotient topology. The map $q$ is open,
since $q^{-1}q(U)=GU$ is open whenever $U$ is open. If $G$ is compact, then
$q$ is also perfect and $X/G$ is Tychonoff (de Vries~\cite{Vr-book75}).
We use covering dimension, with $\dim X=\dim\beta X$ for Tychonoff spaces.
All $G$-spaces in this section have jointly continuous actions.

For a compact Lie group $G$, Palais~\cite[Corollary~1.7.32]{Palais} proved that
$\dim X/G\leq\dim X$ for separable metrizable $G$-spaces $X$.
Deo and Tripathi~\cite{DT} obtained the inequality for finite-dimensional
paracompact Hausdorff $G$-spaces. Theorem~\ref{t:Palais} gives it for every
Tychonoff $G$-space.

\begin{thm}[Generalization of Palais' theorem] \label{t:Palais}
\cite{Me-diss85}, \cite[Theorem~2.24]{Me-sing89}
Let $G$ be a compact Lie group and $X$ a Tychonoff $G$-space.
Then $\dim X/G\leq\dim X$.
\end{thm}
\begin{proof}
We may assume that $n=\dim X$ is finite. Let $\{U_1,\ldots,U_m\}$ be a
finite cozero covering of $Y=X/G$. Choose continuous functions
$u_j\colon Y\to[0,1]$ with $U_j=\{u_j>0\}$. Dividing each $u_j$ by their
sum defines a map $a\colon Y\to\Delta^{m-1}$ whose $j$-th coordinate is
positive exactly on $U_j$.

Apply Theorem~\ref{t:Eq-Pas-Fact} to $a\circ q\colon X\to a(Y)$.
It factors through an equivariant surjection $f\colon X\to Z$, where $Z$
is metrizable, $\dim Z\leq n$ and $w(Z)\leq w(G)\cdot w(a(Y))\leq\aleph_0$.
The second map $Z\to a(Y)$ is constant on orbits, since $f$ is onto and
$a\circ q$ is invariant. Thus there are induced maps
$Y\to Z/G\to a(Y)$ whose composite is $a$. By Palais' theorem,
$\dim Z/G\leq\dim Z\leq n$. The orbit space $Z/G$ is metrizable since
$G$ is compact. Its covering by the inverse images of the positive
coordinate sets in $a(Y)$ has a finite open refinement of multiplicity
at most $n+1$. The members of this refinement are cozero sets in $Z/G$.
Their inverse images in $Y$ give a cozero refinement of $\{U_1,\ldots,U_m\}$
of the same or smaller multiplicity. Hence $\dim Y\leq n$.
\end{proof}

\subsection{Dimension of the greatest $G$-compactification}
\sk

The greatest ambit $\beta_G G$ of the left translation action can have
dimension greater than $\dim G$, as the following exercise shows.

\begin{exer} \label{exer:uniqGcomp} \leavevmode
\begin{enumerate}
\item Let $G$ be a precompact group. Show that its Raikov completion
$G\hookrightarrow\widehat G$ is, up to equivalence, its unique proper
$G$-compactification for the left translation action.
\item For a dense cyclic subgroup $G$ of the circle $\T$, deduce that
$\dim G=0$ and $\dim\beta_G G=\dim\T=1$.
\end{enumerate}
\end{exer}

The first assertion is the case $H=\{e\}$ of the following result.

\begin{fact} \label{f:SmSt} (Yu. Smirnov and L. Stoyanov~\cite[Theorem~3]{SmSt})
Let $H$ be a closed subgroup of $G$ and $\bar H$ its closure in the Raikov
completion $\widehat G$. If $K=\widehat G/\bar H$ is compact, then the
natural embedding $j\colon G/H\to K$ is, up to equivalence, the unique
proper $G$-compactification of $G/H$.
\end{fact}
\begin{proof}
Since $G\cap\bar H=H$, the map $j$ is injective. For every open set
$U\subseteq\widehat G$ one has $U\bar H=UH$, by density of $H$ in $\bar H$.
Thus $(U\bar H)\cap G=(U\cap G)H$. This gives the coset topology on
$j(G/H)$, which is dense in $K$.

Let $b\colon G/H\hookrightarrow B$ be any proper $G$-compactification.
The action on the compact space $B$ extends to $\widehat G$ by
Theorem~\ref{t:bicompl-quasib}. The stabilizer of $b(eH)$ is closed and
contains $H$, hence contains $\bar H$. The orbit map therefore induces a
$\widehat G$-map $p\colon K\to B$ with $p\circ j=b$. Its compact image
contains the dense subspace $b(G/H)$, so $p$ is onto. If $p(z)=b(eH)$,
choose a net $j(x_i)\to z$. Then $b(x_i)\to b(eH)$, so $x_i\to eH$ in
$G/H$ because $b$ is an embedding. Hence $z=j(eH)$. By transitivity of
$\widehat G$ on $K$ every fiber is a singleton, and $p$ is a homeomorphism.
\end{proof}

\begin{exer} \label{ex:cyclic-dim}
	Generalize Exercise~\ref{exer:uniqGcomp}(2). For each
	$n=0,1,\ldots,\infty$ give the abstract group $\Z$ a precompact
	metrizable Hausdorff group topology such that the resulting group $G$
	satisfies $\dim G=0$ and $\dim\beta_G G=n$.
\end{exer}

Recall that $\dim\beta_G G=0$ if and only if $G$ is non-archimedean
(Lemma~\ref{l:firstpart}). For the additive group $G=\R^n$, Smirnov's
calculation in~\cite[Theorem~2.8]{Isbell59} gives small uniform dimension
$n$ for the Euclidean uniformity. This is the covering dimension of its
Samuel compactification, so $\dim\beta_G G=n$ by Theorem~\ref{t:G/H}.

\begin{fact} \label{f:orbit-max-comp}
For a compact group $G$ and a Tychonoff $G$-space $X$, the natural map
identifies $(\beta_G X)/G$ with $\beta(X/G)$ over $X/G$
\cite{AS}, \cite[Corollary~4.10]{Ants}.
\end{fact}
\begin{proof}
Put $Y=X/G$ and $K=(\beta_G X)/G$. The orbit map induces a continuous
map $i\colon Y\to K$ with dense image. For every continuous
$f\colon Y\to[0,1]$, the invariant map $f\circ q$ extends to a continuous
invariant map on $\beta_G X$, by giving $[0,1]$ the trivial action.
It descends to a continuous function on $K$ extending $f$ along $i$.
Since these functions determine the topology of the Tychonoff space $Y$,
$i$ is an embedding. The extension property identifies $K$ with $\beta Y$.
\end{proof}

\begin{question}[Zambakhidze] \label{q:qZamb}\openquestionindex{q:qZamb}{lifting compactifications of orbit spaces (Zambakhidze)}
Let $G$ be a compact group, $X$ a Tychonoff $G$-space, and $B(X/G)$ a
proper compactification of $X/G$. Under which conditions does there exist
a proper $G$-compactification $B_G(X)$ of $X$ such that $B_G(X)/G$ is
equivalent to $B(X/G)$ over $X/G$?
\end{question}

Antonyan~\cite[Theorem~2]{Ant-z} obtained such a lift when every point at
which $X$ fails to be locally compact is fixed by $G$. This includes every
locally compact $X$. Ageev~\cite{Ag} obtained a lift for zero-dimensional
compact $G$ when $X$ and $B(X/G)$ are metrizable. For extensions over
hereditarily paracompact spaces see also Ageev and Repov{\accent20 s}.
The published statement~\cite[Theorem~1]{AgeevRepovs10} concerns embeddings
into such spaces. The revised preprint~\cite[Theorem~1.4]{AgeevRepovs10}
assumes that the embedding is closed.

\begin{example} \label{ex:orbit-obstruction} \emph{(An obstruction to lifting)}
A lift can fail to exist even for $S=\Z/2\Z$~\cite{TBE1979}.
Give $R=\N$, an uncountable set $C$, and $L=\N\times S$ the discrete topology.
In the product $B=R^*\times C^*\times L^*$ of their one-point compactifications,
take the dense grid $R\times C\times L$ together with the ends
$(r,\infty,\infty)$ and $(\infty,c,\infty)$. Call this subspace $Y$.
Construct a double cover $X\to Y$ by trivializing over each row and column.
Over $(r,c,(n,\varepsilon))$ the row and column labels $a$ and $b$
are coordinates for the same two points, related by $b=a+\varepsilon$.
The charts are clopen with discrete overlaps,
so $X$ is Hausdorff with a clopen base. Translation of labels gives
$X/S=Y$.

In a compact lift choose disjoint closed neighborhoods $F_{r,0},F_{r,1}$
of the lifts of each row end. Except in finitely many columns and levels,
both row labels lie in their respective neighborhoods. Choose $c$ outside
the countably many excluded columns. Similarly separate the lifts of its
column end by closed neighborhoods $E_0,E_1$ and choose a nonexceptional
row $r$. For each $(a,b)\in S^2$, follow row label $a$ at $(r,c,(n,b-a))$
as $n\to\infty$. Compactness gives a cluster point in $F_{r,a}\cap E_b$
over $(r,c,\infty)$. These four disjoint intersections give four points
in one fiber, although an $S$-orbit has at most two.
\end{example}

\begin{remark} \label{ex:IncrDim}
For compact groups which are not Lie groups the orbit map can raise
dimension. Williams~\cite[p.~329]{Williams63} constructed a free action
of the group $G$ of $p$-adic integers on a one-dimensional compact metrizable
space $X$ with $\dim X/G=2$. Williams also explains the relation to
Kolmogorov's earlier dimension-raising open map. See also Smirnov~\cite{Smirnov82}.
We use this example in Theorem~\ref{main-dim}.
\end{remark}

Antonyan and Megrelishvili asked whether $\dim\beta_G G=\dim G$ for locally compact groups
\cite[Question~6.1]{Me-MaxEqComp}. Pym's local structure theorem gives an
affirmative answer in full generality.

\begin{thm} \label{q:AntMegr} \AIproofmark[OpenAI Codex]
For every locally compact Hausdorff group $G$, the greatest ambit of its
left translation action satisfies
\[
   \dim\beta_G G=\dim G.
\]
\end{thm}
\begin{proof}
Put $S=\beta_G G$. By Theorem~\ref{t:G/H}, $S$ is the Samuel
compactification for the right uniformity of $G$. A bounded continuous
function $f$ on $G$ is uniformly continuous for this uniformity precisely when
\[
   \sup_{t\in G}|f(ut)-f(t)|\longrightarrow 0 \qquad (u\to e).
\]
Indeed, two points $s,t$ are close for the right uniformity when
$st^{-1}$ is close to $e$, and then $s=(st^{-1})t$. This is the algebra
denoted by $\mathrm{LUC}(G)$ in Pym's theorem, where the name refers to
left translations. Thus Pym's compactification $G^{\mathrm{LUC}}$ is $S$.

\smallskip
\noindent\emph{The lower bound.} We first show that
\[
   \dim G=\sup\{\dim C:C\subseteq G\ \text{compact}\}.
\]
Choose a compact symmetric identity neighborhood $A$ in $G$. The subgroup
$H=\bigcup_{m\geq1}A^m$ is open and $\sigma$-compact. It is locally compact
and Lindel\"of, hence paracompact. The group $G$ is the topological sum of
the cosets of $H$, so it too is paracompact and normal. Each compact
$C\subseteq G$ is closed, whence $\dim C\leq\dim G$. Conversely, the
countable closed sum theorem applied to the compact sets $A^m$ bounds
$\dim H$ by the displayed supremum. The disjoint sum theorem gives
$\dim G=\dim H$. Now $G$ embeds in $S$, so each such $C$ is also a closed
subspace of the compact Hausdorff space $S$. Thus $\dim G\leq\dim S$.
This proves the assertion if $\dim G$ is infinite.

\smallskip
\noindent\emph{The upper bound.} Suppose $n=\dim G<\infty$.
By Pym's local structure theorem~\cite[p.~172]{Pym99}
(see also~\cite[Theorem~1.2]{FilaliGalindo17}), every point of $S$ has
an open neighborhood homeomorphic to $V\times\beta D$, where $V$ is open
in $G$ and $D$ is discrete. In such a chart, choose a compact neighborhood
$C\subseteq V$ of the first coordinate of the point. Then
$C\times\beta D$ represents a compact neighborhood of the point in $S$,
and $\dim C\leq n$ by the preceding argument.

To see that $\dim(C\times\beta D)\leq n$, take a finite open cover.
For each $z\in\beta D$ cover $C\times\{z\}$ by finitely many open
rectangles refining the cover and meeting the slice. Their second
factors have a common clopen neighborhood $W_z$ of $z$.
Take a finite clopen partition refining the cover by the $W_z$.
For each cell $P\subseteq W_z$ refine the corresponding first factors
by a finite open cover of $C$ of multiplicity at most $n+1$.
Crossing its members with $P$ and using disjointness of the cells
gives the desired refinement.
Finally, finitely many such compact neighborhoods cover $S$,
so the finite closed sum theorem gives $\dim S\leq n$.
\end{proof}

The additive group $\Q$ with its usual topology gives an incomplete example with $\dim\Q=0$ and $\dim\beta_{\Q}\Q=\dim\beta_{\R}\R=1$.

\noindent\emph{Local compactness is essential even for Polish abelian groups.}
By Lemma~\ref{l:firstpart}, $\dim\beta_G G=0$ characterizes
non-archimedean groups among Hausdorff topological groups.

In the real Banach space $c_0$ with its supremum norm, consider the additive group
\[
   G=\{x=(x_n)\in c_0 : n x_n\in\Z \text{ for every } n\geq1\}.
\]
Each coordinate condition is closed, so $G$ is a closed subgroup of $c_0$
and hence Polish. Every nonzero $x\in G$ attains its supremum norm at some
coordinate, since $x_n\to0$. Thus $\|x\|_\infty$ is rational. Balls in $G$
of positive irrational radius are therefore clopen, and $\dim G=0$.
On the other hand, $e_n/n\to0$ for the standard unit vectors $e_n$, so
$G$ is nondiscrete. Its open unit ball contains no nontrivial subgroup,
since $\|kx\|_\infty=k\|x\|_\infty$ for $k\geq1$. Hence $G$ is not
non-archimedean, and Lemma~\ref{l:firstpart} gives $\dim\beta_G G>0=\dim G$.
For the general result on zero-dimensional nondiscrete closed subgroups
of Banach spaces see Ancel, Dobrowolski and Grabowski~\cite{AncelDG94}.

Even a zero-dimensional compact group can raise dimension in passing to
the greatest equivariant compactification.

\begin{thm} \label{main-dim} \cite[Proposition~3]{Me-Ex88}
There exists a zero-dimensional compact metrizable group $G^\ast$ and a
locally compact Polish $G^\ast$-space $Z$ such that
$\dim Z=1$ and $\dim\beta_{G^\ast} Z=2$.
\end{thm}
\begin{proof}
Take the orbit map $q\colon X\to Y=X/G$ from Remark~\ref{ex:IncrDim},
where $\dim X=1$ and $\dim Y=2$. Form the special equivariant sum
(Section~\ref{s:CountExVr}) of countably many copies $(G_k,X_k)$ of $(G,X)$.
Thus $G^\ast=\prod_k G_k$, $Z=\bigsqcup_k X_k$, and $G^\ast$ acts on $X_k$
through its $k$-th coordinate. This action is continuous on each open
set $G^\ast\times X_k$. The group $G^\ast$ is compact, metrizable and
zero-dimensional. The countable topological sum $Z$ is locally compact
and Polish, with $\dim Z=1$.

Put $K=\beta_{G^\ast} Z$. The invariant map $Z\to Y$ given by $q$ on
each copy extends to a continuous map $p\colon K\to Y$, with $Y$ carrying
the trivial action. Choose a finite open covering $\gamma$ of $Y$ with
no open refinement of multiplicity at most two. If $\dim K\leq1$, then
$p^{-1}(\gamma)$ has a finite open refinement $\{O_1,\ldots,O_m\}$ of
multiplicity at most two. Choose an open shrinking $\{W_1,\ldots,W_m\}$
with $\overline{W_j}\subseteq O_j$. By joint continuity and compactness of
each $\overline{W_j}$ there is a common identity neighborhood $V$ in $G^\ast$
such that $VW_j\subseteq O_j$ for every $j$. For all sufficiently large
$k$, the entire $k$-th coordinate subgroup lies in $V$. Fix such a $k$.
The saturated open sets $G_k(W_j\cap X_k)$ cover $X_k$ and are contained
in $O_j\cap X_k$, respectively. Their images under $X_k\to Y$ therefore
refine $\gamma$ and still have multiplicity at most two, a contradiction.
Hence $\dim K\geq2$.

For the upper bound observe that $G^\ast$ fixes $R=K\setminus Z$ pointwise.
Indeed, an element of finite support fixes all but finitely many
summands pointwise. Their union has closure containing $R$, since the
omitted finite union is compact. Now use density of the finite-support
subgroup in $G^\ast$.

Since $Z$ is locally compact, $R$ is closed. Thus the orbit map embeds $R$
as a closed subspace of $K/G^\ast=\beta(Z/G^\ast)$ by Fact~\ref{f:orbit-max-comp}.
Here $Z/G^\ast$ is the topological sum of countably many copies of $Y$,
so $\dim R\leq\dim\beta(Z/G^\ast)=2$. The countable closed sum theorem
applied to $R$ and the $X_k$ gives $\dim K\leq2$.

Alternatively, each fiber of $K\to K/G^\ast$ is a zero-dimensional coset
space of the profinite group $G^\ast$, so the dimension-lowering
theorem~\cite[Theorem~14]{Pasynkov81} also applies.
\end{proof}

\begin{remark} \label{r:special-sum-dim}
	For any compact Hausdorff group $G$ acting continuously on a nonempty
	compact Hausdorff space $X$, the special sum $Z=\bigsqcup_{k\geq1}X_k$, with $G^\ast=G^\N$ acting on each $X_k$ through its $k$-th coordinate,
	satisfies
	\[
	\dim\beta_{G^\ast} Z=\max\{\dim X,\dim(X/G)\}.
	\]
	The argument with the fixed remainder gives the upper bound.
	Conversely, $K=\beta_{G^\ast} Z$ contains a closed copy of $X$.
	If $\dim K=n<\infty$, apply the shrinking and saturation argument above
	to any finite open covering of $X/G$, with multiplicity at most $n+1$
	in place of two. The images of the saturated sets have this same bound
	since each such set contains every orbit it meets. Thus $\dim(X/G)\leq n$.
\end{remark}

\section*{Notes to Chapter~\thechapter}

The factorization theorems of S.~Marde{\accent20 s}i\'c, B.A.~Pasynkov and
W.~Kulpa~\cite{Mardesic60,Pasynkov68,Kulpa70,Kulpa73} suggested the following
question. Given a map of a $G$-space $X$ into a space of small weight, can
we choose the intermediate space so that it still carries the action of $G$?
The original map need not be equivariant. Even the map of $X$ into a
finite-dimensional simplex associated with a covering of $X/G$ leads to
a useful application.

In my Ph.D. thesis (Tbilisi, 1985)~\cite{Me-diss85} I studied this question
by means of uniformities. The point is to retain the prescribed coverings
while controlling the dimension and the weight of the new uniformity.
The associated Hausdorff space gives a factor, and a directed family of
such factors gives an approximation~\cite{Me-sing89}. For compact $X$ the
image in the limit is closed as well as dense.

There are two different universality problems here. In the equivariant
version of Nagata's theorem (Theorem~\ref{t:Eq-Nagata}) we fix the group $G$.
When the group itself varies, a fundamental result is V.~Uspenskij's theorem
on the universality of the homeomorphism group of the Hilbert cube~\cite{Usp-86}
(Corollary~\ref{usem}(2)). I came to this result independently through the study of transformation groups.
Using a theorem of J.~West, I obtained an equivariant version of Uspenskij's theorem,
published in 1996~\cite[Theorem~2.5 and Corollary~2.6]{Me-FreeTGr96}. For uncountable
weights, J.~van Mill~\cite[Theorem~1.2]{Mill26} obtained, under the Continuum Hypothesis,
a universal $P$-group of weight $\mathfrak c$ for $P$-groups of weight at
most $\mathfrak c$.

R.~Palais~\cite[Corollary~1.7.32]{Palais} proved the orbit-space inequality
for compact Lie groups acting on separable metrizable spaces. S.~Deo and
H.S.~Tripathi~\cite{DT} treated finite-dimensional paracompact Hausdorff
spaces. Factorization allows us to apply the metrizable result to each
finite cozero covering of the orbit space of an arbitrary Tychonoff
$G$-space (Theorem~\ref{t:Palais}).

My example of 1988~\cite{Me-Ex88}, in which the greatest equivariant
compactification raises dimension, answered a question of Yu.M.~Smirnov.
It uses the special equivariant sum of J.~de Vries~\cite{Vr-book75} and
an action of the $p$-adic integers due to R.F.~Williams~\cite{Williams63}.
The same construction of a special sum occurs in the metric fan of
Section~\ref{s:CountExVr}. In both examples an identity neighborhood in
the product group contains the whole acting group of each sufficiently
late summand.

For the action of a locally compact group on itself by left translations,
the answer is different. The local structure theorem of J.~Pym~\cite{Pym99}
(see also~\cite{FilaliGalindo17}) gives a product of an open part of the
group and a zero-dimensional compact space. This is the local fact behind
the equality in Theorem~\ref{q:AntMegr}.

\chapter{Free topological \texorpdfstring{$G$}{G}-groups and related ideas}
\label{ch: FreeTopG-sp}

The principal idea of this chapter is to introduce and study \textit{free topological $G$-groups}. It leads to a    question when a continuous action on a space $X$ induces a \emph{jointly continuous} action on its free topological group. Each individual translation extends to a continuous automorphism, and each orbit map on the free group is continuous. These two facts do not, in general, imply joint continuity.

For locally compact acting groups the answer is positive, including the uniform version. For general acting groups it can be negative even when the original action is isometric. We prove both assertions directly from the universal property. We then discuss the different behaviour of free abelian and non-archimedean groups and the application to epimorphisms.
One of the remarkable applications of free topological $G$-groups is Pestov's criterion for epimorphisms.

All groups are Hausdorff, all topological spaces are Tychonoff, and all uniform spaces are separated. A uniformity on a topological space is understood to be compatible. Uniform maps into topological groups refer to their \emph{two-sided uniformity}. Except where expressly stated,
continuity of an action means joint continuity.

\section{Universal objects and the lifting question}

Let $F(X)$ be the Markov free topological group of $X$. For a uniform
space $(X,\U)$, its uniform free topological group $F(X,\U)$ is
characterized by a uniform map $i\colon X\to F(X,\U)$ such that every uniform
map $f \colon X\to H$ into a topological group extends uniquely to a continuous
homomorphism $\bar f \colon F(X,\U)\to H$. The map $i$ is a uniform embedding,
and the underlying abstract group is free on $i(X)$.
If $\U_{max}$ is the finest compatible uniformity of $X$, then
\[
F(X,\U_{max})=F(X).
\]
We use $A(X,\U)$ and $L(X,\U)$ for the analogous free abelian group and
free locally convex space. For $A(X,\U)$ the targets are Hausdorff abelian
groups. For $L(X,\U)$ they are Hausdorff locally convex spaces with their
additive uniformity, and the extensions are continuous linear maps
\cite[Definition~2 and Theorem~1]{Raikov}. The corresponding topological
versions use $\U_{max}$. For the group constructions and neighbourhood
descriptions see \cite[Theorem~2.5]{Pest-Cat} and \cite{pes85,Tk,Sip,Us-free}.

\begin{defin}\label{d:freeG} \cite[\S3]{Me-FreeTGr96}, \cite[Definition~1]{Me-OverSemAct96}
	A \emph{$G$-group} is a topological group $P$ equipped with a jointly continuous
	action of $G$ by automorphisms. Let $\pi \colon G\times X\to X$ be a continuous
	action. Its \emph{free topological $G$-group} is a $G$-group $F_G(X)$,
	together with a continuous $G$-map $i_G \colon X\to F_G(X)$, such that every
	continuous $G$-map $f \colon X\to P$ into a $G$-group extends uniquely to a
	\emph{continuous equivariant homomorphism} $\bar f \colon F_G(X)\to P$.
	For $F_G(X,\U)$ the maps $i_G$ and $f$ are required to be uniformly
	continuous for the two-sided uniformities on the target groups.
	The extension $\bar f$ is again a continuous equivariant homomorphism.
	We also write $F(X,\pi)$ and $F(X,\U,\pi)$, respectively.
\end{defin}

For each test map $f$, form the pair $(\langle f(X)\rangle,f)$.
Take the product over representatives of their isomorphism classes.
Each such subgroup is $G$-invariant and has cardinality at most
$\max\{|X|,\aleph_0\}$. The diagonal image of $X$ generates a subgroup
of this product with the required universal property. The canonical map
$i_G$ may identify distinct points of $X$. For instance, in
Example~\ref{ex:HnotA} its image is a singleton. Thus $F_G(X)$ need
not be free on the original set $X$. Since the canonical image generates
each free $G$-group, there are continuous surjective homomorphisms
\[
q \colon F(X)\longrightarrow F_G(X),\qquad
q_{\U} \colon F(X,\U)\longrightarrow F_G(X,\U).
\]
Equalities between these free objects below always mean that the
\emph{canonical comparison} is a topological isomorphism.

For the uniform lifting problem we assume that each translation of $X$
is uniformly continuous, or equivalently that the uniformity is saturated.
The induced algebraic action is
\[
\alpha_g(x_1^{\varepsilon_1}\cdots x_n^{\varepsilon_n})
=(gx_1)^{\varepsilon_1}\cdots(gx_n)^{\varepsilon_n}.
\]
The universal property makes each $\alpha_g$ a continuous automorphism.
Every orbit map $g\mapsto\alpha_g(w)$ is continuous, since $w$ is a
finite word and the original orbit maps and the group operations are
continuous. These facts give separate continuity. For joint continuity
it remains to check that for every identity neighbourhood $W$ in $F(X,\U)$
there are identity neighbourhoods $O$ in $G$ and $V$ in $F(X,\U)$ such
that $\alpha_g(V)\subseteq W$ for all $g\in O$. Indeed, continuity of
the orbit maps and $\alpha_g(wv)=\alpha_g(w)\alpha_g(v)$ then give
joint continuity everywhere. The same observations apply to $A(X,\U)$
and, using finite linear combinations, to $L(X,\U)$.

\begin{defin}\label{d:absolut}
	A topological $G$-space is \emph{automorphizable} if it admits an
	equivariant topological embedding into a $G$-group. It is
	\emph{precisely automorphizable} if $q:F(X)\to F_G(X)$ is a topological
	isomorphism. The uniform versions use uniform embeddings and $q_{\U}$.
	A $G$-space is \emph{absolutely non-automorphizable} if every continuous
	$G$-map into a $G$-group is constant.
\end{defin}

\begin{lem}\label{l:long}
	Let $G$ act continuously on $X$ and, in the uniform case, by uniform
	homeomorphisms of $(X,\U)$.
	\begin{enumerate}
		\item $X$ is automorphizable if and only if $i_G:X\to F_G(X)$ is a
		topological embedding. The analogous assertion holds for uniform embeddings.
		\item The induced action on $F(X)$ is jointly continuous if and only if
		$F_G(X)=F(X)$.
		\item The induced action on $F(X,\U)$ is jointly continuous if and only
		if $F_G(X,\U)=F(X,\U)$.
		\item Analogous criteria hold for free abelian groups and free locally
		convex spaces in their respective equivariant categories.
	\end{enumerate}
\end{lem}
\begin{proof}
	If an embedding $f:X\to P$ factors as $f=\bar f\circ i_G$, then $i_G$
	is an embedding: continuity of $\bar f$ and the embedding property of
	$f$ give continuity of the inverse on $i_G(X)$. For the uniform assertion
	use that continuous homomorphisms are uniformly continuous for the
	two-sided uniformities. The converse is immediate.

	If the lifted action on the ordinary free object is continuous, the
	extension of any equivariant map is equivariant because this identity
	holds on the generators. Thus that object already has the equivariant
	universal property. The reverse implication follows by transporting
	the continuous action across the canonical isomorphism. The same
	argument applies in the abelian and linear categories.
\end{proof}

Recall from Definition~\ref{d:qb} that $(X,\U)\in\Unif^G$ means that
the action is jointly continuous and $\pi$-uniform. The latter condition
implies saturation and can be written
\[
\forall E\in\U\ \forall g_0\in G\ \exists O\in N_{g_0}(G)
\ \exists D\in\U:\quad
(gx,gy)\in E\quad(g\in O,\ (x,y)\in D).
\]
Here $O$ may depend on $E$ and $g_0$. Uniform equicontinuity of the
whole acting group means that one can take $O=G$ for every $E$ and $g_0$.

\begin{prop}\label{p:UnifEqEmb}
	If the action on $(X,\U)$ is continuous and uniformly equicontinuous,
	then $i_G:(X,\U)\to F_G(X,\U)$ is a uniform embedding.
\end{prop}
\begin{proof}
	The equivariant linearization in Theorem~\ref{t:discussion1} embeds
	$(X,\U)$ uniformly into a locally convex $G$-space, hence into its
	additive $G$-group. Apply Lemma~\ref{l:long}(1). The same proof works for
	a saturated uniformity if the orbit maps are continuous and some identity
	neighbourhood acts uniformly equicontinuously.
\end{proof}

In Example~\ref{ex:failure-free} the action is isometric, so the proposition
gives a uniform equivariant embedding into a $G$-group. The lifted action
on $F(X,\U)$ fails to be jointly continuous. Since $\U=\U_{max}$ in this
example, it also answers \cite[Question~5.2]{Me-opit07} in the negative.

\section{Compact families and locally compact acting groups}

For a compact Hausdorff space $K$ and a Hausdorff topological group $H$,
let $C(K,H)$ carry pointwise multiplication and the compact-open topology.
A base at the identity consists of the sets
$[K,O]=\{f\in C(K,H):f(K)\subseteq O\}$, where $O$ ranges over the open
symmetric identity neighbourhoods in $H$. Products and inverses are
controlled pointwise. For fixed $f\in C(K,H)$, compactness of $f(K)$
gives an identity neighbourhood $V$ with $f(k)Vf(k)^{-1}\subseteq O$
for every $k\in K$. Thus $C(K,H)$ is a topological group. Its basic
two-sided entourages consist of the pairs $(f,h)$ satisfying
\[
f(k)^{-1}h(k)\in O,\qquad h(k)f(k)^{-1}\in O \qquad (k\in K).
\]
These give the uniformity of uniform convergence on $K$ for the
two-sided uniformity of $H$.

\begin{lem}\label{l:compact-free}
	Let $G$ act by uniform homeomorphisms on $(X,\U)$ and let
	$K\subseteq G$ be compact. Suppose that each orbit map $g\mapsto gx$
	is continuous on $K$ and that $K$ acts uniformly equicontinuously on $X$.
	Then its induced family of automorphisms is uniformly equicontinuous on
	$F(X,\U)$ for the two-sided uniformity.
\end{lem}
\begin{proof}
	Write $F=F(X,\U)$ and define
	\[
	j_K:X\longrightarrow C(K,F),\qquad j_K(x)(g)=i(gx).
	\]
	Continuity of the orbit maps on $K$ gives $j_K(x)\in C(K,F)$.
	Given a symmetric $O\in N_e(F)$, uniform
	continuity of $i$ and uniform equicontinuity of $K$ give $D\in\U$
	such that, for $(x,y)\in D$ and $g\in K$,
	\[
	i(gx)^{-1}i(gy)\in O,\qquad i(gy)i(gx)^{-1}\in O.
	\]
	This says exactly that $j_K$ is uniformly continuous into the
	two-sided uniformity of $C(K,F)$. The universal property extends it to
	a continuous homomorphism
	$
	J_K \colon F\longrightarrow C(K,F).
	$
	Evaluation at $g$ gives a homomorphism agreeing with $\alpha_g$ on
	the generators. Therefore $J_K(w)(g)=\alpha_g(w)$ for all $w\in F$.
	The identity neighbourhood $V=J_K^{-1}([K,O])$ satisfies
	$
	\alpha_g(V) \subseteq O \ (g\in K).
	$
	For homomorphisms this condition gives uniform equicontinuity for
	both group uniformities, since differences are preserved by each
	$\alpha_g$.
\end{proof}

\begin{thm}\label{t:LC-uniform}\label{pr:LC-F-Unif}
	Let $G$ be locally compact and $(X,\U)\in\Unif^G$. Then the induced
	action on $F(X,\U)$ is jointly continuous and
	\[
	F_G(X,\U)=F(X,\U).
	\]
	Every compact subset of $G$ acts uniformly equicontinuously on this
	free group.
\end{thm}
\begin{proof}
	By Exercise~\ref{exer:K-equic}(2) and Lemma~\ref{l:compact-free}, each
	compact $K\subseteq G$ acts uniformly equicontinuously on $F=F(X,\U)$.
	On $K\times F$ the action is $(g,w)\mapsto J_K(w)(g)$, which is continuous
	by compact-open evaluation. Each $g_0\in G$ has a compact neighbourhood
	$K$, so the action is jointly continuous everywhere. Lemma~\ref{l:long}(3)
	gives the canonical isomorphism.
\end{proof}

\begin{cor} \label{c:loc-precompact-lift}
	Let a locally precompact group $G$ act continuously by uniform
	homeomorphisms on $(X,\U)$. The induced action on $F(X,\U)$ is jointly
	continuous if and only if the action on $X$ is $\pi$-uniform, that is,
	$(X,\U)\in\Unif^G$. These conditions are equivalent to
	$F_G(X,\U)=F(X,\U)$.
\end{cor}
\begin{proof}
	Write $F=F(X,\U)$. If the action on $F$ is jointly continuous, then
	Proposition~\ref{p:allUnqb} gives $\pi$-uniformity for its two-sided
	uniformity. Restricting to the uniformly embedded generators gives
	$\pi$-uniformity on $X$. This implication holds for every $G$.

	Conversely, suppose $(X,\U)\in\Unif^G$. The Raikov completion $\widehat G$
	is locally compact. By Theorem~\ref{t:bicompl-quasib}, the action extends
	to the uniform completion $(\widehat X,\widehat{\U})$ with
	$(\widehat X,\widehat{\U})\in\Unif^{\widehat G}$. By
	Theorem~\ref{t:LC-uniform}, $\widehat G$ acts jointly continuously on
	$F(\widehat X,\widehat{\U})$.

	The inclusion $X\hookrightarrow\widehat X$ induces a continuous
	homomorphism $u\colon F\to F(\widehat X,\widehat{\U})$. To see that
	$u$ is a topological embedding, let $\widehat F$ be the Raikov
	completion of $F$. The generator map $X\to F\hookrightarrow\widehat F$
	extends uniformly to $\widehat X\to\widehat F$, hence by freeness to a
	continuous homomorphism $v\colon F(\widehat X,\widehat{\U})\to\widehat F$.
	The composite $vu$ agrees on $X$ with the completion embedding
	$F\hookrightarrow\widehat F$, so they agree on $F$. Thus $u$ is an
	embedding. It is $G$-equivariant on generators and hence on $F$.
	Restricting the completed action to $G\times u(F)$ proves joint
	continuity. The last equivalence follows from Lemma~\ref{l:long}(3).
\end{proof}

\begin{cor}\label{t:LC-F}
	For every continuous action of a locally compact group $G$ on a
	Tychonoff space $X$, the induced action on $F(X)$ is jointly continuous.
\end{cor}
\begin{proof}
	By Theorem~\ref{c:LCqB}, $(X,\U_{max})\in\Unif^G$, so the assertion
	follows from Theorem~\ref{t:LC-uniform} and $F(X,\U_{max})=F(X)$.
\end{proof}

\begin{thm}\label{t:LC}
	If $G$ is locally compact and $(X,\U)\in\Unif^G,$ the induced
	actions on $A(X,\U)$ and $L(X,\U)$ are jointly continuous. The same
	is true for $A(X)$ and $L(X)$ for every Tychonoff $G$-space $X$.
\end{thm}
\begin{proof}
	For $A=A(X,\U)$ the proof of Theorem~\ref{t:LC-uniform} applies with
	the abelian group $C(K,A)$. For $E=L(X,\U)$ the topology of uniform
	convergence on a compact $K\subseteq G$ makes $C(K,E)$ locally convex.
	Its defining seminorms are $f\mapsto\sup_{g\in K}p(f(g))$ for
	continuous seminorms $p$ on $E$. They are finite by compactness of $f(K)$.
	As in Lemma~\ref{l:compact-free}, the map $j_K\colon X\to C(K,E)$ is
	uniformly continuous, so it extends to a continuous linear map
	$J_K\colon E\to C(K,E)$. Evaluation at $g$ agrees with $\alpha_g$ on
	the generators, hence on their linear span $E$. Compact-open evaluation
	on compact neighbourhoods now gives joint continuity as in
	Theorem~\ref{t:LC-uniform}. Taking $\U=\U_{max}$ and applying
	Theorem~\ref{c:LCqB} gives the assertions for $A(X)$ and $L(X)$.
\end{proof}

The introduction to \cite{Me-OverSemAct96} credits Eisenberg \cite{Eis}
with the result for $A(X)$. De Vries \cite[Corollary~2.9]{Vr-Stek84}
proved joint continuity of the canonical action on $L(X)$.
For locally compact groups, \cite[Proposition~3.13]{Me-FreeTGr96}
states the uniform $F$ and $L$ identities and their topological
specializations. Its proof invokes Lemma~3.12 and Proposition~3.11 of
that paper. For locally compact semigroups,
\cite[Theorem~14]{Me-OverSemAct96} states the topological $F$, $A$ and $L$
identities, invoking Proposition~12 and Lemma~13 there.
Proposition~3.11 assumes saturation and uniform equicontinuity on $X$
of some identity neighbourhood in $G$. Proposition~12 assumes a continuous
action such that each parameter has a neighbourhood acting uniformly
equicontinuously on $X$. Both propositions assert the canonical $F$ and $L$
identities. Their proofs infer that the same neighbourhood acts uniformly
equicontinuously on the free group and invoke an analogous argument for
$L(X,\U)$. Examples~\ref{ex:failure-free} and~\ref{ex:failure-linear}
refute the respective conclusions even for isometric actions.

Theorems~\ref{t:LC-uniform} and~\ref{t:LC} prove the locally compact
group conclusions independently. The same argument proves the topological
assertions of \cite[Theorem~14]{Me-OverSemAct96}. Let a locally compact semigroup $S$ act continuously
on $X$, let $K$ be a compact neighbourhood of $s_0\in S$, and take
$B=F(X)$, $A(X)$ or $L(X)$ with generator map $i$. By joint continuity
and compactness of $K$, the map $x\mapsto[s\mapsto i(sx)]$ into $C(K,B)$
is continuous for the compact-open topology. It extends to a continuous
homomorphism (respectively, linear map) $J_K\colon B\to C(K,B)$.
Evaluation gives $J_K(b)(s)=s\cdot b$ on generators and hence on $B$.
Continuity of evaluation on $K\times C(K,B)$ gives joint continuity near $s_0$.

\section{Counterexamples and lifting assertions}
\label{s:CountLift}

\begin{ex}\label{ex:failure-free} (\AIproofmark[OpenAI Codex])
	There is a continuous isometric action of the Polish group
	$G=\Z^{\N}$ on a complete bounded metric space $(X,d)$ such that
	the induced action on $F(X,\mathcal U_d)$ is not jointly continuous.
	Moreover, $\mathcal U_d=\mathcal U_{max}$, so this is also an example
	for the Markov free topological group $F(X)$.
\end{ex}
\begin{proof}
	Give each factor of $G$ the discrete topology. Put
	\[
	D=\{a_{n,k}:n\in\N,\ k\in\Z\},\quad
	I=\{b_t:0\leq t\leq1\},\quad X=D\sqcup I.
	\]
	Set $d(b_s,b_t)=|s-t|$, and set $d(x,y)=1$ for distinct points
	whenever at least one belongs to $D$. The diameter is one. A Cauchy
	sequence is eventually in $I$ or eventually constant in $D$, so $X$ is
	complete. Define
	\[
	g\cdot a_{n,k}=a_{n,k+g_n},\qquad g\cdot b_t=b_t.
	\]
	Every translation is an isometry. The action is jointly continuous
	since the image of each isolated point depends on one discrete coordinate
	of $G$ and the clopen component $I$ is fixed pointwise.

	In the usual affine matrix group
	\[
	H=\left\{\begin{pmatrix}a&b\\0&1\end{pmatrix}:a>0,\ b\in\R\right\}
	\]
	write $A_k=\left(\begin{smallmatrix}2^k&0\\0&1\end{smallmatrix}\right)$
	and $T_t=\left(\begin{smallmatrix}1&t\\0&1\end{smallmatrix}\right)$.
	The map
	\[
	f(a_{n,k})=A_k,\qquad f(b_t)=T_t
	\]
	is uniformly continuous into the two-sided uniformity of $H$.
	Indeed, pairs at distance less than $1$ are either equal discrete
	points or interval points, and for the latter both group differences
	are $T_{t-s}$. There is no restriction on values at distinct points
	of the uniformly discrete component.

	Extend $f$ to a continuous homomorphism $\Phi:F\to H$, where
	$F=F(X,\mathcal U_d)$. The set
	\[
	W=\Phi^{-1}\left\{\begin{pmatrix}a&b\\0&1\end{pmatrix}:|b|<1\right\}
	\]
	is an identity neighbourhood. If the lifted action were continuous
	at $(0,e_F)$, there would be identity neighbourhoods $U\subseteq G$
	and $V\subseteq F$ with $g\cdot V\subseteq W$ for $g\in U$.
	Choose a finite $S\subset\N$ such that
	\[
	\{g:g_j=0\ (j\in S)\}\subseteq U,
	\]
	and choose $n\notin S$. For this fixed $n$,
	\[
	w_{n,t}=a_{n,0}b_tb_0^{-1}a_{n,0}^{-1}\longrightarrow e_F
	\quad(t\downarrow0).
	\]
	Choose $t>0$ with $w_{n,t}\in V$, and then $k\geq0$ with
	$2^kt\geq1$. The element $g$ supported on coordinate $n$, with
	$g_n=k$, belongs to $U$, but
	\[
	\Phi(g\cdot w_{n,t})=A_kT_tA_k^{-1}=T_{2^kt}.
	\]
	Its upper-right entry is at least $1$, so $g\cdot w_{n,t}\notin W$,
	the required contradiction. Here $b_0$ denotes a generator,
	not the identity of the free group.
	Each lifted automorphism is continuous by freeness. Each word involves
	only finitely many rows of $D$, so it has an open stabilizer and its
	orbit map is locally constant.

	Finally, every compatible uniformity restricts to the usual unique
	uniformity on the compact subspace $I$. Each of its entourages
	therefore contains all sufficiently close interval pairs, and also
	the diagonal of $D$. It contains a $d$-entourage. Thus
	$\mathcal U_d$ is the finest compatible uniformity. Every identity
	neighbourhood in $G$ projects onto $\Z$ in some coordinate, so $G$ is
	outside the locally precompact case of Corollary~\ref{c:loc-precompact-lift}.
\end{proof}

\begin{remark}\label{r:correction}
	Example~\ref{ex:failure-free} disproves the nonabelian free-group conclusion of \cite[Proposition 12]{Me-OverSemAct96} and
	\cite[Proposition 3.11]{Me-FreeTGr96}, even under global uniform
	equicontinuity on $X$. The locally compact group conclusion follows
	from Theorem~\ref{t:LC-uniform}.
	The proof of \cite[Theorem~5.2]{GM-NewAlg08} also used the free-group
	identity for a compatible invariant metric.
\end{remark}

The obstruction is conjugation. To locate it in the usual
neighbourhood descriptions, let $j(x,y)=x^{-1}y$ and
$j^*(x,y)=xy^{-1}$. Pestov's description uses arbitrary assignments
$\Psi:F(X)\to\U$ and the sets
\[
\Upsilon_\Psi=
\bigcup_{w\in F(X)}w\bigl(j(\Psi(w))\cup j^*(\Psi(w))\bigr)w^{-1},
\]
followed by symmetrized products of a sequence of such sets
\cite{pes85}, \cite[Theorem~2.5]{Pest-Cat}, \cite[\S1.4]{Sip}.
The action sends the conjugating word $w$ to $gw$. To control these
factors term by term, one would need an entourage $E_w$ for each $w$
and a single identity neighbourhood $U$ such that
$gE_w\subseteq\Psi(gw)$ for every $w$ and $g\in U$.
In Example~\ref{ex:failure-free}, take
$\Psi(a_{n,k})=\{(x,y):d(x,y)<2^{-k}\}$ for all $n$ and $k\geq0$,
and set $\Psi(w)=X\times X$ elsewhere. Each value is $G$-invariant.
Given $U$, choose an unrestricted coordinate $n$ as in the proof.
For $w=a_{n,0}$ the condition would force $E_w$ to lie in every
$\Psi(a_{n,k})$, $k\geq0$. Their intersection is the diagonal, which
is not an entourage since $I$ has nonisolated points.

\begin{ex}\label{ex:failure-linear}
	(\AIproofmark[OpenAI Codex][inline])
	Global uniform equicontinuity on $X$ does not guarantee joint
	continuity on $L(X,\U)$ either. Thus the linear conclusion in the
	two propositions cited in Remark~\ref{r:correction} also needs correction.
\end{ex}
\begin{proof}
	Use $G=\Z^{\N}$ and just the discrete space
	$D=\{a_{n,k}:n\in\N,k\in\Z\}$ from the preceding example, with
	its discrete uniformity. The action is continuous and isometric.
	Every map from $D$ into a uniform space is uniformly continuous,
	so $f(a_{n,k})=2^k$ extends to a continuous linear functional
	$\ell:L(D)\to\R$. Let $W=\ell^{-1}((-1,1))$.
	For arbitrary identity neighbourhoods $U\subseteq G$ and
	$V\subseteq L(D)$ choose an unrestricted coordinate $n$ as above.
	There is $t>0$ with $t\,i(a_{n,0})\in V$, by continuity of scalar
	multiplication. Choose $k$ with $2^kt\geq1$ and $g\in U$ supported
	at $n$, with $g_n=k$. Then
	\[
	\ell\bigl(g\cdot(t\,i(a_{n,0}))\bigr)=t2^k\geq1.
	\]
	Thus the lifted action fails to be jointly continuous at $(0,0)$.
	Each lifted operator is continuous by freeness, and every finite
	linear combination has an open stabilizer, so its orbit map is continuous.
	The groups $F(D)$ and $A(D)$ are discrete, and each finite word has an
	open stabilizer. Hence their lifted actions are jointly continuous.
\end{proof}

\begin{remark}\label{r:global-eq-not-needed}
	Joint continuity should not be confused with uniform equicontinuity
	of the whole lifted family. The latter can fail even when $G$ is
	locally compact. In Example~\ref{ex:failure-free}, replace $G$ by
	the discrete group $\Z$, replace $D$ by $\{a_k:k\in\Z\}$, and
	let $m\cdot a_k=a_{k+m}$. Each $m$ induces a continuous automorphism,
	so discreteness of $\Z$ gives joint continuity. Let $\Phi$ be induced
	by $a_k\mapsto A_k$ and $b_t\mapsto T_t$, and put
	$w_t=a_0b_tb_0^{-1}a_0^{-1}$. As $m\to+\infty$, we have
	$w_{2^{-m}}\to e$, while $\Phi(m\cdot w_{2^{-m}})=T_1$ for every
	$m\geq0$. Thus the whole lifted family fails to be uniformly
	equicontinuous. If $G$ is compact and $(X,\U)\in\Unif^G$, then
	Exercise~\ref{exer:K-equic}(2) and Lemma~\ref{l:compact-free} give
	uniform equicontinuity of the whole lifted family on $F(X,\U)$.
	For $F(X)$, Theorem~\ref{c:LCqB} supplies this hypothesis for $\U_{max}$.
\end{remark}

\section{Positive results without local compactness}

\subsection{Abelian and balanced free groups}

A topological group is \emph{balanced}, or SIN, if it has a base of
conjugation-invariant identity neighbourhoods. Let $F_b(X,\U)$
be the free uniform group in this class.

\begin{prop}\label{p:balanced-lifting}
	Let $G$ act by uniform homeomorphisms on $(X,\U)$ with continuous
	orbit maps. Suppose some identity neighbourhood $P\subseteq G$ acts uniformly
	equicontinuously on $X$. Then the induced actions on $A(X,\U)$
	and $F_b(X,\U)$ are jointly continuous. If the whole group acts
	uniformly equicontinuously on $X$, the whole lifted family is
	uniformly equicontinuous on each of these two groups.
\end{prop}
\begin{proof}
	For a balanced group $H$, the group of continuous functions
	$C(P,H)$ with uniform convergence on all of $P$ is a Hausdorff
	balanced topological group, whether or not $P$ is compact.
	Invariant identity neighbourhoods of $H$ give invariant
	neighbourhoods $[P,O]$ in this function group. If $H$ is abelian,
	so is $C(P,H)$.
	Take $H=A(X,\U)$ or $F_b(X,\U)$ with generator map $i$.
	As in Lemma~\ref{l:compact-free}, uniform equicontinuity of the family indexed by $P$
	makes $x\mapsto[g\mapsto i(gx)]$ a uniform map into $C(P,H)$.
	Its extension $J\colon H\to C(P,H)$ satisfies $J(w)(g)=gw$
	by equality on generators. For each invariant identity neighbourhood
	$O$ in $H$, the neighbourhood $V=J^{-1}([P,O])$ satisfies
	$gV\subseteq O$ for all $g\in P$. This gives uniform equicontinuity
	of the lifted family indexed by $P$. Each lifted automorphism is continuous by freeness, and each
	word has a continuous orbit map. Joint continuity follows from
	Exercise~\ref{e:simple-qb}(2). Taking $P=G$ proves the last assertion.
\end{proof}

Under the hypotheses of Proposition~\ref{p:balanced-lifting}, the uniform
$G$-map from $X$ into $F_b(X,\U)$ gives a factorization
\[
F(X,\U)\xrightarrow{q_{\U}}F_G(X,\U)\longrightarrow F_b(X,\U).
\]
Since $F_b(X,\U)$ is abstractly free on $X$
\cite[Lemma~4.8 and proof of Theorem~4.12]{MeSh-FrNA13}, the composite
is the algebraic isomorphism induced by the identity on $X$.
Thus the surjection $q_{\U}$ is an algebraic isomorphism.
In Example~\ref{ex:failure-free} the topology of $F_G(X,\U)$ is strictly
coarser on this abstract free group, since equality would give joint
continuity on $F(X,\U)$ by Lemma~\ref{l:long}(3).
For an earlier topological example, see the translation action of $\Q$
on itself in \cite[Example~3.14]{Me-FreeTGr96}.

For a free locally convex space, the function-group argument in
Proposition~\ref{p:balanced-lifting} encounters a further obstruction.
Uniform convergence on a noncompact parameter set need not make
the space of all continuous vector-valued functions a topological
vector space. For instance, if $f(s)=s$ on $\R$, then $tf$ fails to
converge uniformly to zero as $t\to0$. Example~\ref{ex:failure-linear}
gives a discontinuous lift on the free locally convex space.

Pestov obtained joint continuity of the balanced lift for globally
uniformly equicontinuous actions. See the remarks following
\cite[Proposition~12]{Me-OverSemAct96} and
\cite[Proposition~3.11]{Me-FreeTGr96}. Proposition~\ref{p:balanced-lifting}
requires uniform equicontinuity only on an identity neighbourhood.

\subsection{Non-archimedean free groups}
\label{sec:ufna}

A uniform space is non-archimedean if its uniformity has a base of
equivalence relations. A topological group is non-archimedean if
it has a base of open subgroups. Write $F_{\sna}(X,\U)$,
$A_{\sna}(X,\U)$ and $B_{\sna}(X,\U)$ for the free uniform
non-archimedean group, abelian group and Boolean group, respectively.
These are defined by the corresponding universal properties
\cite{MeSh-FrNA13}. Write $\operatorname{Eq}(\U)$ for the uniform
equivalence relations on $X$.

Megrelishvili and Shlossberg prove the Boolean case of the following
theorem in \cite[Theorem~7.6]{MeSh-FrNA13} and state the abelian and
balanced non-archimedean cases in \cite[Remark~7.7]{MeSh-FrNA13}.

\begin{thm}\label{thm:aunaMeny}\label{thm:auna}\label{t:coinc}
	Let $(X,\U)$ be non-archimedean and let $(X,\U)\in\Unif^G$.
	Then the induced actions on $A_{\sna}(X,\U)$ and
	$B_{\sna}(X,\U)$ are jointly continuous, and their canonical
	maps from $(X,\U)$ are uniform $G$-embeddings. In particular,
	$(X,\U)$ is uniformly automorphizable in the non-archimedean class.
\end{thm}
\begin{proof}
	For either free group, an identity neighbourhood base consists of
	the subgroups
	\[
	\langle E\rangle=\langle x-y:(x,y)\in E\rangle,
	\qquad E\in\operatorname{Eq}(\U)
	\]
	\cite[Theorem~4.14]{MeSh-FrNA13}. The map to the discrete free
	abelian, or Boolean, group on $X/E$ has kernel $\langle E\rangle$.
	In particular, $x-y\in\langle E\rangle$ exactly when $(x,y)\in E$,
	so the canonical copy of $X$ has uniformity $\U$. Any finite set of
	distinct letters is separated by some $E\in\operatorname{Eq}(\U)$.
	The quotient maps therefore separate distinct words.

	Given $E$ and $g_0$, $\pi$-uniformity supplies
	$D\in\operatorname{Eq}(\U)$ and a neighbourhood $O$ of $g_0$
	such that $gD\subseteq E$ for $g\in O$. Hence
	\[
	g\langle D\rangle\subseteq\langle E\rangle\qquad(g\in O).
	\]
	This proves quasiboundedness of the lifted action. Every orbit map
	is continuous because the generators have continuous orbit maps
	and the group is algebraically generated by them. Joint continuity
	follows from Exercise~\ref{l:q-cont}, since each translation is a
	continuous automorphism by freeness.
\end{proof}

The condition $(X,\U)\in\Unif^G$ is necessary for a uniform
$G$-embedding into a $G$-group. Indeed, the target's two-sided
uniformity is $\pi$-uniform by Proposition~\ref{p:allUnqb}, and this
property restricts to the embedded copy of $X$. On the source, $\pi$-uniformity
and continuous orbit maps already imply joint continuity by
Exercise~\ref{l:q-cont}.

For the balanced non-archimedean free group $F^b_{\sna}(X,\U)$, the
normal closures of $\{x^{-1}y:(x,y)\in E\}$ form an identity
neighbourhood base. They are the kernels of the maps to the discrete
free groups on $X/E$ \cite[Lemma~4.11 and Theorem~4.13(2)]{MeSh-FrNA13}.
If $gD\subseteq E$, then $g$ sends the normal closure for $D$ into
the one for $E$. The same proof gives joint continuity under the
hypotheses of Theorem~\ref{thm:auna}.

\begin{ex}\label{q:ContNA}\label{ex:failure-NA}
	The corresponding assertion for the \emph{unrestricted} free
	non-archimedean group is false, even for a continuous isometric
	action on a countable complete ultrametric space. This answers the
	question left open in \cite[Remark~7.7]{MeSh-FrNA13}.
\end{ex}
\begin{proof}
	Again take $G=\Z^{\N}$ and $D=\{a_{n,k}:n\in\N,k\in\Z\}$.
	Replace the fixed interval by a fixed convergent sequence
	\[
	S=\{b_\infty\}\cup\{b_m:m\geq1\}.
	\]
	Give $S$ the ultrametric
	\[
	d(b_m,b_\infty)=2^{-m},\qquad
	d(b_m,b_l)=\max\{2^{-m},2^{-l}\}\quad(m\ne l),
	\]
	and give distinct pairs involving $D$ distance $1$.
	The space is complete since a Cauchy sequence eventually lies in
	the compact set $S$ or is eventually constant in $D$. The action
	$g a_{n,k}=a_{n,k+g_n}$ fixing $S$ is isometric. Its orbit maps
	are continuous, hence so is the action by Exercise~\ref{e:simple-qb}(1).

	Use the non-archimedean group $H=\operatorname{Sym}(\Z)$ with
	pointwise convergence on the discrete set $\Z$. Let
	$\sigma(j)=j+1$ and let $\tau_m$ interchange $m$ and $m+1$.
	Define
	\[
	f(a_{n,k})=\sigma^k,\qquad f(b_m)=\tau_m,
	\qquad f(b_\infty)=1_H.
	\]
	Since $\tau_m\to1_H$, the restriction to the compact space $S$
	is continuous, hence uniformly continuous into the two-sided
	uniformity of $H$. The discrete component is uniformly isolated,
	so $f$ is uniformly continuous on $X=D\sqcup S$.
	It extends to a continuous homomorphism
	$\Phi:F_{\sna}(X,\mathcal U_d)\to H$.

	Let $W=\Phi^{-1}(\operatorname{Stab}_H(0))$. For arbitrary
	identity neighbourhoods $U$ in $G$ and $V$ in the free group,
	choose a basic identity neighbourhood contained in $U$ and fix a
	coordinate $n$ outside its finite set of restricted coordinates.
	Since $b_m\to b_\infty$, for sufficiently large $m$ we have
	\[
	w_{n,m}=a_{n,0}b_mb_\infty^{-1}a_{n,0}^{-1}\in V.
	\]
	Choose $g\in U$ supported at $n$, with $g_n=-m$. Then
	\[
	\Phi(g\cdot w_{n,m})=\sigma^{-m}\tau_m\sigma^m=\tau_0,
	\]
	which moves $0$. Thus $g\cdot w_{n,m}\notin W$, proving failure
	of joint continuity at the pair of identities. The lifted action is
	separately continuous. Each translation is continuous by freeness,
	and each word has an open stabilizer since it uses only finitely
	many rows of $D$. The identical proof works for $F(X,\mathcal U_d)$.
\end{proof}

Suppose $(X,\U)$ is non-archimedean and $(X,\U)\in\Unif^G$.
If $G$ is locally compact, a compact identity neighbourhood $K$
acts uniformly equicontinuously on $X$ by Exercise~\ref{exer:K-equic}(2).
For a non-archimedean group $H$, the sets $[K,O]$, with $O$ an open
subgroup of $H$, form a base of open subgroups at the identity of
$C(K,H)$. The proof of Lemma~\ref{l:compact-free} therefore gives
uniform equicontinuity on $K$ for the lift to $F_{\sna}(X,\U)$.
Continuity of the orbit maps gives joint continuity.

In fact, under the same hypotheses on $(X,\U)$, local precompactness of
$G$ suffices for joint continuity on $F_{\sna}(X,\U)$.
\begin{proof}
	Write $F=F(X,\U)$ and $N=F_{\sna}(X,\U)$. The canonical homomorphism
	$F\to N$ is continuous and identifies their underlying abstract free
	groups \cite[Theorem~3.9(2)]{MeSh-FrNA13}. The two topologies have
	the same open subgroups. Indeed, if $V$ is an open subgroup of $F$,
	the action on the discrete left coset space induces a continuous
	homomorphism $F\to\operatorname{Sym}(F/V)$ for the topology of
	pointwise convergence. The symmetric group is non-archimedean,
	so the restriction to $X$ extends to a continuous homomorphism
	on $N$. The inverse image of the stabilizer of the coset $V$ is
	$V$, hence $V$ is open in $N$. The converse follows from continuity
	of $F\to N$.

	By Corollary~\ref{c:loc-precompact-lift} the lift to $F$ is jointly
	continuous. Let $W$ be an open subgroup of $N$. Since $W$ is open
	in $F$, there are identity neighbourhoods $O$ in $G$ and $V$ in $F$
	with $gV\subseteq W$ for every $g\in O$. The subgroup
	$H=\bigcap_{g\in O}g^{-1}W$ contains $V$, so it is open in $F$ and
	hence in $N$. Now $gH\subseteq W$ for every $g\in O$. As the open
	subgroups $W$ form an identity neighbourhood base in $N$, this gives
	quasiboundedness of the lift. Every word has a continuous orbit map,
	so Exercise~\ref{l:q-cont} gives joint continuity.
\end{proof}

\subsection{An ultrametric realization}
\label{sbs:gun}

The non-archimedean embedding theorem has the following geometric
form, useful when the original uniformity is metrizable.

\begin{thm}\label{t:AE} \cite[Theorem~8.2]{MeSh-FrNA13}
	Let $(X,d)$ be a nonempty ultrametric space and suppose that
	$(X,\mathcal U_d)\in\Unif^G$. There is an ultra-normed Boolean
	$G$-group $E$ and a closed isometric $G$-embedding $X\to E$.
	The group $E$ is naturally topologically isomorphic to
	$B_{\sna}(X,\mathcal U_d)$. The action on $E$ is jointly continuous;
	it is not asserted to preserve the particular ultra-norm.
\end{thm}
\begin{proof}[Construction and proof]
	Fix $x_0\in X$, adjoin a point $\theta$, and extend the ultrametric by
	\[
	\bar d(x,\theta)=\max\{1,d(x,x_0)\}.
	\]
	The strong triangle inequalities follow directly from those for $d$.
	Identify $B(X)$ with the finite subsets of $X$, with symmetric
	difference as addition. For $u\in B(X)$ let $S(u)=u$ when $|u|$
	is even and $S(u)=u\cup\{\theta\}$ when it is odd. Set
	\[
	\|0\|=0,\qquad
	\|u\|=\min_{\mathcal M}\ \max_{\{x,y\}\in\mathcal M}\bar d(x,y)
	\quad (u\ne0),
	\]
	where $\mathcal M$ runs over the finitely many perfect matchings of
	the even set $S(u)$.

	This is positive for $u\ne0$. To check the strong triangle
	inequality, superimpose minimizing matchings for $S(u)$ and $S(v)$ as a
	multigraph, retaining repeated edges. Vertices
	common to the two sets have degree two; the other vertices are
	precisely $S(u+v)$ and have degree one. Discard cycles and replace
	each remaining path by its endpoint pair. The ultrametric inequality
	shows that no pair costs more than the largest edge on its path.
	Thus $\|u+v\|\leq\max\{\|u\|,\|v\|\}$. For $x\ne y$ the unique
	matching of $\{x,y\}$ gives $\|x-y\|=d(x,y)$.

	For $0<\varepsilon<1$, the ball $\{u:\|u\|<\varepsilon\}$ is
	exactly the subgroup generated by $x-y$ with $d(x,y)<\varepsilon$.
	Indeed, a matching of this size cannot use $\theta$, and each pair
	lies in one class of the equivalence relation $d<\varepsilon$.
	Conversely, such generators lie in the ball, which is a subgroup.
	These balls give exactly the topology of $B_{\sna}(X,\mathcal U_d)$.
	The action is $g\cdot u=\{gx:x\in u\}$, so the singleton embedding
	is equivariant. Joint continuity follows from Theorem~\ref{thm:auna}.

	Finally, the singleton copy of $X$ is closed. Given a finite subset
	$u\notin X$, choose $\varepsilon<1$ so that the distinct points of
	$u$ lie in distinct $d<\varepsilon$ classes. In the discrete
	Boolean quotient on these classes, the image of $u$ has $|u|\ne1$
	points, whereas every singleton has one. Its coset of the open
	kernel is therefore disjoint from $X$.
\end{proof}

In the Graev maximality property one fixes the extension $\bar d$ to
$X\cup\{\theta\}$, identifying $\theta$ with $0$ in $B(X)$.
Indeed, if an ultra-norm $\sigma$ satisfies
$\sigma(x-y)\leq\bar d(x,y)$ for $x,y\in X\cup\{\theta\}$, then
summing the pairs in a minimizing matching gives $\sigma(u)\leq\|u\|$.
The transportation formulation over the field of two elements appears
in \cite[Theorem~4.2 and Example~4.2]{MeSh-transp16}.

\section{Epimorphisms and Stone actions}\label{s:ep}

\begin{fact}\label{pest}\emph{(Pestov \cite{Pest-epic}, \cite[Theorem~4.3.3]{Pe-where99})}
	Let $f\colon M\to G$ be a continuous homomorphism and let
	$H=\overline{f(M)}$. Then $f$ is an epimorphism in the category of
	Hausdorff topological groups if and only if the canonical map
	$G/H\to F_G(G/H)$ is constant.
\end{fact}

To pass from $f(M)$ to $H$, observe that the equalizer of two
continuous homomorphisms from $G$ to a Hausdorff group is closed.
For the closed-subgroup form of the criterion see \cite[Theorem~2.1]{PU}.
If the canonical map is constant with value $b$, then $b$ generates
$F_G(G/H)$ and is fixed by $G$. The constant map $G/H\to\Z$ with
value $1$, for $\Z$ discrete with trivial action, induces a continuous
homomorphism inverse to $n\mapsto b^n$. Thus $F_G(G/H)$ is infinite
cyclic and discrete.

\begin{remark}\label{non-aut}\label{r:exCosets}
	Let $X=\mathbb S^1$ and give $G=\Homeo(X)$ the compact-open topology.
	Uspenskij showed that the inclusion of a point stabilizer $H$ in $G$
	is an epimorphism \cite[Theorem~1]{Usp-epic93}, \cite{Usp-epic}.
	Rotations give a continuous section of evaluation, so $G/H\cong X$.
	By Fact~\ref{pest}, every continuous $G$-map from $X$ into a $G$-group
	is constant and $F_G(X)$ is cyclic discrete. See also
	Example~\ref{ex:HnotA}(2). The induced action on $F(X)$ is separately
	continuous by freeness and the finite-word formula. Joint continuity
	would make the generator embedding $X\to F(X)$ a nonconstant
	$G$-map into a $G$-group.
\end{remark}

\begin{thm}\label{epic=dense}
	Let $f\colon M\to G$ be an epimorphism in the category of Hausdorff
	topological groups and put $H=\overline{f(M)}$. Each of the
	following conditions implies that $H=G$:
	\begin{enumerate}
		\item the right coset uniformity on $G/H$ is non-archimedean;
		\item $G$ is non-archimedean;
		\item $H$ is open in $G$.
	\end{enumerate}
\end{thm}
\begin{proof}
	For (1), the natural action on the right-uniform coset space $G/H$
	is continuous and $\pi$-uniform by Exercise~\ref{e:easy}(2).
	Theorem~\ref{thm:auna} embeds
	it equivariantly into a non-archimedean Boolean $G$-group.
	If $H\ne G$, this is a nonconstant $G$-map, contradicting
	Fact~\ref{pest}.
	For (2), if $U$ is an open subgroup of $G$, its orbits on $G/H$
	form a uniform equivalence relation. A neighbourhood base of such
	$U$ gives a base for the right coset uniformity, so apply (1).
	For (3), use the discrete uniformity on the discrete space $G/H$.
	All permutations preserve it and the action is continuous.
	Apply Theorem~\ref{thm:auna} and Fact~\ref{pest} again.
\end{proof}

Theorem~\ref{epic=dense} and the following categorical refinement are
Theorems~7.8 and~7.9 of \cite{MeSh-FrNA13}, respectively. Part~(2) of
Theorem~\ref{epic=dense} also appears as Theorem~6.7 in the longer
preprint version of \cite{MS1}. Part~(3) is due to Fay \cite{Fay75}.
Here the right coset uniformity can be strictly coarser than the
discrete uniformity. For $G=S_{\N}$ with the pointwise topology and $H$
a point stabilizer, $G/H\cong\N$ is discrete. The orbits of the
pointwise stabilizer of a finite set consist of singletons in that
set and one infinite orbit on its complement.

\begin{thm}\label{epic-NA}
	A morphism in the category of non-archimedean groups is an
	epimorphism in that category if and only if its range is dense.
\end{thm}
\begin{proof}
	Density implies the cancellation property because target groups
	are Hausdorff. Conversely, let $f\colon M\to G$ have nondense range,
	put $H=\overline{f(M)}$, and let $X=G/H$. Set
	$E=B_{\sna}(X,\U_R)$ for the right coset uniformity and let
	$b=i(H)\in E$. By Theorem~\ref{thm:auna},
	$E$ is a non-archimedean $G$-group. In $P=E\rtimes G$, the maps
	\[
	s(g)=(0,g),\qquad t(g)=(b-gb,g)
	\]
	are continuous homomorphisms since $t$ is the conjugate of $s$ by
	$(b,e_G)$. Their equalizer is the stabilizer of $b$, which is $H$
	by equivariance and injectivity of $i$.

	The group $P$ is non-archimedean. To verify this, take an open
	subgroup $N\subseteq E$ and an identity neighbourhood in $G$.
	Continuity provides open subgroups $V\subseteq E$ and
	$U\subseteq G$ inside the prescribed neighbourhoods with
	$U\cdot V\subseteq N$. The subgroup generated by $U\cdot V$
	is open, lies in $N$, and is $U$-invariant. Its semidirect
	product with $U$ is the required open subgroup of $P$.
	Thus $s\circ f=t\circ f$ witnesses the failure of epimorphy
	already in the non-archimedean category.
\end{proof}

\subsection{Profinite realizations of Stone actions}

For background on free profinite groups see L.~Ribes and
P.A.~Zalesskii~\cite{RZ}.

\begin{thm}\label{p:aut}\label{t:Stone-profinite} \cite[\S~8.1]{MeSh-FrNA13}
	Every continuous action of a topological group $G$ on a Stone
	space $X$ extends to a continuous action by automorphisms on
	the free profinite group $F_{\scriptscriptstyle Pro}(X)$.
	The canonical map $X\to F_{\scriptscriptstyle Pro}(X)$ is an
	equivariant embedding. In particular, every Stone $G$-space is
	automorphizable in the profinite, hence non-archimedean, class.
\end{thm}
\begin{proof}
	Let $P=F_{\scriptscriptstyle Pro}(X)$. Continuous maps from $X$
	to finite groups extend to continuous homomorphisms from $P$,
	and the kernels of these homomorphisms form an identity
	neighbourhood base. Clopen sets separate points of $X$, so
	maps to the group of order two show that $X\to P$ is injective;
	compactness then makes it an embedding. The subgroup generated
	by $X$ is dense in $P$.

	Each translation of $X$ extends to a continuous automorphism
	$\alpha_g$ of $P$. Fix a continuous homomorphism $q:P\to Q$
	to a finite group, and write $f=q|_X$. Continuity of the action
	and compactness of $X$ give an identity neighbourhood $U$ in
	$G$ such that
	\[
	f(gx)=f(x)\qquad(g\in U,\ x\in X).
	\]
	For example, cover $X$ by finitely many neighbourhoods on each
	of which this equality follows from joint continuity and the
	clopen fibres of $f$, and intersect the corresponding
	neighbourhoods of $e_G$.
	It follows by density that $q\alpha_g=q$ on all of $P$ for
	$g\in U$. Thus, for $v\in\ker q$ and $p\in P$,
	\[
	q\bigl(\alpha_g(pv)\bigr)=q(p)\qquad(g\in U).
	\]
	This proves joint continuity at $(e_G,p)$, and hence everywhere.
\end{proof}

The result also holds for a precompact non-archimedean uniform space
$(X,\U)\in\Unif^G$. Its completion $\widehat X$ is Stone and carries
the extended continuous action by Theorem~\ref{t:bicompl-quasib}.
Uniform maps into profinite groups extend uniquely to $\widehat X$,
so $F_{\scriptscriptstyle Pro}(X,\U)\cong F_{\scriptscriptstyle Pro}(\widehat X)$.

For nonempty Stone spaces, the usual cardinal convention gives
\[
w\bigl(F_{\scriptscriptstyle Pro}(X)\bigr)
=\max\{\aleph_0,w(X)\}.
\]
Indeed, each clopen set is a finite union of basic open sets by
compactness. Thus there are at most $\max\{\aleph_0,w(X)\}$ finite
clopen partitions. Each gives only countably many maps to finite groups
up to isomorphism of the target. The cosets of the corresponding kernels
form a base, with finitely many cosets for each kernel. The embedding gives the
lower bound $w(X)$. The constant map $X\to\widehat\Z$ with value $1$
induces a surjection, since its compact image contains the dense
cyclic subgroup. This gives the lower bound $\aleph_0$.
In particular $F_{\scriptscriptstyle Pro}(X)$ is metrizable exactly
when $X$ is metrizable \cite[Theorem~5.1]{MeSh-FrNA13}.
For $X=\varnothing$ the free profinite group is trivial.

Joint continuity on $X$ is necessary for an equivariant embedding
into a jointly continuous action. For a separately continuous Stone
action which fails this condition, see Example~\ref{ex:two-sequences}.

\subsection{Algebraic freeness}\label{s:algebraic-freeness}

The canonical map $i_G\colon X\to F_G(X)$ may identify distinct
points of $X$. Can other relations arise among the generators?

\begin{thm} \label{t:free-image} \AIproofmark[OpenAI Codex]
For every automorphizable $G$-space $X$ the canonical homomorphism
$q\colon F(X)\to F_G(X)$ is an algebraic isomorphism. It suffices
that $X$ admit an injective continuous $G$-map into a $G$-group.

More generally, for an arbitrary $G$-space $X$ the set $Y=i_G(X)$
of distinct images of points of $X$ is a free basis of the abstract
group $F_G(X)$.\index[t]{algebraic freeness of $F_G(X)$}
Thus $\ker q$ is the normal subgroup of $F(X)$ generated by all
$xy^{-1}$ with $i_G(x)=i_G(y)$. The same assertions hold for
$F_G(X,\U)$ and $q_{\U}$ with uniformly continuous $G$-maps.
\end{thm}

\begin{proof}
Let $Y$ be a $G$-subspace of a $G$-group $H$. We will topologize
the abstract free group $F_a(Y)$ so that it becomes a Hausdorff
$G$-group containing $Y$ as a uniform $G$-subspace. Write
$\widehat w$ for the evaluation of a word $w$ in $H$.

Consider a pairing $\mathcal P$ of all positions of a word
$w=y_1^{\varepsilon_1}\cdots y_{2n}^{\varepsilon_{2n}}$
($\varepsilon_i=\pm1$). We require opposite signs in each pair and
exclude crossings, i.e., pairs $(i,k),(j,l)$ with $i<j<k<l$.
Paired letters may be distinct.
For $\mathcal Q\subseteq\mathcal P$ let
$w_{\mathcal Q}$ be the subword formed by the positions of all pairs
in $\mathcal Q$, in their original order. For an open $U\in N_e(H)$
let $W_U$ consist of the
elements admitting such a paired word (possibly empty) with
\[
                 \widehat{w_{\mathcal Q}}\in U
                 \quad\text{for every }\mathcal Q\subseteq\mathcal P.
\]

\emph{This condition survives free reduction.}
When cancelling two consecutive inverse letters, drop their pair if
they are paired together. Otherwise pair their former partners with
one another. Their signs are opposite. No crossing arises, since
the interval between the ends of any untouched pair contains both
cancelled positions or neither, hence both former partners or neither.
Selecting the new pair amounts to selecting both old pairs and
cancelling the two inverse letters. Omitting it amounts to omitting
both. Thus every new test has the same value as an old one.

The $W_U$ form a base at $e$ for a group topology. They satisfy
$W_{U\cap V}\subseteq W_U\cap W_V$, $W_U^{-1}=W_{U^{-1}}$ and $W_UW_V\subseteq W_{UV}$
by concatenation. If $w\in W_U$, the test values for a witnessing
pairing form a finite set $D\subseteq U$. Taking an open nbd $V$ of
$e$ with $DV\subseteq U$ gives $wW_V\subseteq W_U$.
For a fixed word $a$, choose an open nbd $V$ of $e$ so that
$dVd^{-1}\subseteq U$ for every evaluation $d$ of a subword of $a$.
Pairing the letters of $a$ with their inverses in $awa^{-1}$ gives
$aW_Va^{-1}\subseteq W_U$. In particular, if $H$ is balanced we
may take $V=U$ for conjugation-invariant $U$, so $F_a(Y)$ is then balanced.

The topology is Hausdorff. Indeed, in a nonempty noncrossing
pairing a shortest pair joins consecutive positions. For a nonempty reduced
word choose $U$ missing the evaluations of all consecutive pairs
of letters with opposite signs. None of these evaluations is $e_H$.
By the reduction argument this word cannot belong to $W_U$.

For $x,y\in Y$, if $x^{-1}y\in U$ in $H$, then $x^{-1}y\in W_U$
in $F_a(Y)$, and similarly for $xy^{-1}$. Conversely, evaluation
maps $W_U$ into $U$ by the test using all pairs. Thus $Y$ is a
uniform subspace. The action of $G$ preserves pairings and acts on
each test value by the same automorphism of $H$. Given $g_0\in G$ and
$U$, choose an open nbd $V$ of $e_H$ so that
$gV\subseteq U$ for all $g$ near $g_0$. Then $gW_V\subseteq W_U$
for all such $g$. The orbit maps are continuous on generators, hence
on words. Joint continuity follows from $g(wv)=(gw)(gv)$.

Now take $H=F_G(X)$ and $Y=i_G(X)$. Denote by $u_y$ the free
generator of $F_a(Y)$ corresponding to $y\in Y$. The continuous
$G$-map $x\mapsto u_{i_G(x)}$ induces a homomorphism
$r\colon H\to F_a(Y)$ by Definition~\ref{d:freeG}. It is inverse to
evaluation $u_y\mapsto y$, since both composites fix the generators.
This proves the assertion about $Y$. Identifying the generators
of $F(X)$ with the same image gives the kernel formula.
Any injective continuous $G$-map into a $G$-group factors through
$i_G$, so $i_G$ is then injective. In the uniform case the map
$x\mapsto u_{i_G(x)}$ is uniformly continuous and the same proof applies.
\end{proof}

For $X=G/\Delta_H$ in Example~\ref{t:diag-balanced} this gives
\[
            F_G(X)\cong_{\rm alg} F_a(X),\qquad
            A_G(X)\cong_{\rm top}\Z,
\]
where $A_G(X)$\index[s]{$A_G(X)$ free abelian $G$-group} is the free
abelian topological $G$-group. Indeed, every continuous $G$-map of
$X$ into an abelian $G$-group is constant, so the map $X\to\Z$
with value $1$ has the required universal property for $\Z$ discrete
with trivial action. Equivalently, for $P=F_G(X)$ the closure of
$[P,P]$ is the kernel of the exponent sum $P\to\Z$, since the
action descends to the Hausdorff abelianization $P/\overline{[P,P]}$.

\subsection{Further questions}
\label{s:conj}\label{q:Cont}

For a continuous uniformly equicontinuous action,
Proposition~\ref{p:UnifEqEmb} gives a uniform equivariant embedding
into a $G$-group. Examples~\ref{ex:failure-free} and~\ref{ex:failure-NA}
show that the induced action can still fail to be jointly continuous
on the ordinary or the non-archimedean free group.
\begin{enumerate}
	\item \emph{Other acting groups and other uniformities.}\openquestionintext{q:lift-uniformities}{\S\ref*{s:conj}(\theenumi)}{jointly continuous lifts to $F(X,\U)$ for general $G$ and $\U$}
	For locally precompact $G$, Corollary~\ref{c:loc-precompact-lift}
	characterizes joint continuity on $F=F(X,\U)$ by $\pi$-uniformity
	of the action on $X$. What hypotheses suffice beyond local
	precompactness? One sufficient condition for $(X,\U)\in\Unif^G$ is
	that $G\times F$ be a $k$-space. For each compact $K\subseteq G$,
	Exercise~\ref{exer:K-equic}(2) and Lemma~\ref{l:compact-free}
	give continuity on $K\times F$ by compact-open evaluation. Every
	compact subset of $G\times F$ projects into such a $K$, so the
	$k$-space property gives joint continuity. This applies, for
	example, to a $k_\omega$-group acting on a compact $X$, since
	$F(X)$ and the product of two $k_\omega$-spaces are $k_\omega$-spaces
	\cite[\S~2 and Corollary~1]{MackMorrisOrdman73}.

	For a fixed action, which compatible saturated uniformities admit a
	jointly continuous lift? For translations of $\Q$ on itself, the
	usual metric is invariant and $\Q$ is locally precompact, so
	Corollary~\ref{c:loc-precompact-lift} gives the lift. For the finest compatible
	uniformity the lift fails to be jointly continuous
	\cite[Example~3.14]{Me-FreeTGr96}.
	\item \emph{Dependence on the target category.}\openquestionintext{q:lift-categories}{\S\ref*{s:conj}(\theenumi)}{lifting actions to non-archimedean, abelian and balanced free groups}
	Let $G$ act by uniform homeomorphisms on a non-archimedean $(X,\U)$
	with continuous orbit maps. Then $\pi$-uniformity is necessary and
	sufficient for a jointly continuous
	lift to $A_{\sna}(X,\U)$, $B_{\sna}(X,\U)$ or $F^b_{\sna}(X,\U)$
	by Theorem~\ref{thm:auna} and the discussion following it.
	For $F_{\sna}(X,\U)$, Example~\ref{ex:failure-NA} shows that
	$\pi$-uniformity alone is insufficient. Which further hypotheses
	on the action suffice in this case? For the ordinary abelian and
	balanced free groups, when can the neighbourhood equicontinuity
	hypothesis of Proposition~\ref{p:balanced-lifting} be weakened?
\end{enumerate}

\section*{Notes to Chapter~\thechapter}

V.~Pestov's criterion (Fact~\ref{pest}) characterizes epimorphisms by
the constancy of the canonical map $G/H\to F_G(G/H)$.
In~\cite[Question~3.15]{Me-FreeTGr96} I asked whether the generators
are algebraically free whenever $X$ is automorphizable. I repeated
the question in~\cite[Question~5.3]{Me-opit07}. For a non-archimedean
$(X,\U)\in\Unif^G$, a positive answer follows from my joint work
with M.~Shlossberg~\cite[Theorem~3.9(2) and Remark~7.7]{MeSh-FrNA13}
using $F^b_{\sna}(X,\U)$ (see Theorem~\ref{thm:auna} and the discussion
following it). This includes every Stone $G$-space by
Exercise~\ref{e:easy}(3).

O.V.~Sipacheva and V.V.~Uspenskij~\cite[p.~22]{SU-Graev87}
use noncrossing pairings of letters with opposite signs in their
construction of Graev pseudometrics and describe how to modify a
pairing under cancellation. For the formula in terms of matches
see L.~Ding and S.~Gao~\cite[Theorem~3.6]{DG-Graev07} and
K.~Slutsky~\cite[Theorem~1.3]{SlutskyGraev}. For cancellation
compare also~\cite[\S4]{DingPolish}. In Theorem~\ref{t:free-image}
we test all subfamilies of a pairing in the given $G$-group.

V.~Pestov and V.~Uspenskij~\cite[Remark~2.3(1)]{PU} explain how the
compression argument of~\cite[Example~3.7]{Me-FreeTGr96} applies to
the epimorphism problem. For the left-right action in
Example~\ref{t:diag-balanced} we compress intervals in both the
domain and the range. In terms of fixed points (cf.~\cite[Theorem~2.1]{PU}),
our conclusion reads
$A^{\Delta_H}=A^G$ for every balanced $G$-group $A$, since a
$\Delta_H$-fixed point $a$ gives the $G$-map $g\Delta_H\mapsto ga$.
In the semidirect product used in the proof, $\sigma$ is fixed by
$\Delta_H$ but not by $G$.

Examples~\ref{ex:failure-free} and~\ref{ex:failure-linear} disprove,
respectively, the conclusions for $F(X,\U)$ and $L(X,\U)$ in
\cite[Proposition~12]{Me-OverSemAct96} and
\cite[Proposition~3.11]{Me-FreeTGr96}. For locally compact $G$ and
$(X,\U)\in\Unif^G$, Theorems~\ref{t:LC-uniform} and~\ref{t:LC}
give independent proofs of the uniform lifting assertions in
\cite[Proposition~3.13]{Me-FreeTGr96}.

\chapter{Enveloping semigroups and affine compactifications}
\label{ch:enveloping}

It is a well known phenomenon that in order to study topological groups we sometimes need to study naturally assigned semigroups. Among others: \textit{enveloping semigroups} and \textit{operator compactifications} associated to Banach representations of $G$.

For every representation $(h,\a)$ of an action $S \times X$ on a normed space $V$, taking
$Q =\overline{co}^{w^*} (\a(X))$, we get natural affine $S$-compactifications $\a \colon X \to Q$.
In Lemma~\ref{aff-descr} we describe all affine compactifications of $X$ in terms of unital closed subspaces of $C(X)$,
in the spirit of the Gelfand-Kolmogoroff theorem.

In Section \ref{s:OCandW} we discuss semigroup compactifications which arise from certain linear representations, the so-called
\emph{operator compactifications}. %
These were studied by Witz \cite{Wi}
and Junghenn \cite{Ju}.
In the weakly almost periodic case this %
approach retrieves the classical work of de Leeuw and Glicksberg \cite{LG1}.
In order to better understand semigroup compactifications and operator compactifications
we need several results about introversion type operators from a very useful book by Berglund--Junghenn--Milnes  \cite{BJM}.

 We obtain in Theorem \ref{e:dist-not} a concrete example of
a semigroup compactification which is not an \emph{operator compactification}.
To every Banach space $V$ we associate a compact right topological affine semigroup $\mathcal{E}(V)$, which we call the enveloping semigroup of $V$. The analysis of these objects heavily depends on properties of matrix coefficients.

Usual duality of Banach spaces (locally convex spaces) and the related topologies and structures play a major role in analysis. Among others: weak-star and weak topologies, various operator topologies, matrix coefficients associated to a given class of (semi) group  representations.

\section{Enveloping semigroups}
\label{s:EnvSem}

Another important hierarchy for topological (semi)groups comes from right topological semigroup compactifications (Definition \ref{d:semcomp}).

\sk

The enveloping semigroup, introduced by R.~Ellis, is one of the basic tools
of topological dynamics. Unless otherwise stated, in this section $S$ is
a semitopological monoid and $X$ is a compact $S$-space with a separately
continuous action. We denote the identity of $S$ by $e$.
With the topology of pointwise convergence and composition of maps,
$X^X$ is a compact right topological semigroup (Exercise~\ref{exer:p-top1}(1)).
Consider the continuous map $j=j_X\colon S\to C_p(X,X)$, $s\mapsto\lambda_s$.
The \textit{enveloping (Ellis) semigroup}\index[t]{enveloping (Ellis) semigroup}
of $(S,X)$ is the pointwise closure
$E(X)=E(S,X):=\operatorname{cl}_p j(S)\subset X^X$.
Indeed, since the translations $\lambda_s$ are continuous,
Remark~\ref{r:closureRTS} implies that $E(X)$ is a right topological semigroup.

\begin{remark} \label{r:env1}
	The monoid homomorphism $j\colon S\to E(X)$ is a right topological
	semigroup compactification of $S$, called the \emph{Ellis compactification}%
	\index[t]{Ellis compactification}. Indeed, $j(e)=id_X$ and
	$j(S)\subseteq\Lambda(E(X))$. The induced action
	$\pi_j\colon S\times E(X)\to E(X)$ is separately continuous, since its
	$x$-coordinate is $(s,p)\mapsto s(px)$ for every $x\in X$.
	The same formula shows that if the action on $X$ is jointly continuous
	then so is $\pi_j$. In this case $j$ is a dynamical semigroup compactification.
	If, in addition, $S=G$ is a topological group, the greatest
	$G$-compactification $\beta_G G$ of $G$ (with the usual left action)
	thus admits a natural continuous onto homomorphism
	$q\colon\beta_G G\to E(X)$ (Exercise~\ref{r:domin}).
	In particular, for discrete $G$ we have $q\colon\beta G\to E(X)$.
\end{remark}

\begin{lem} \label{l:Env-all} (cf.~\cite[Lemma~1.26]{GM-AffComp13})
	Parts (1)--(3) and (5) also hold for semigroups without an identity.
	\ben
	\item
	Let $X$ be a compact semitopological $S$-space and $L$ a subset
	of $C(X)$ such that $L$ separates points of $X$.
	Then the Ellis compactification
	$j\colon S \to E(X)$ is equivalent to the
	compactification of $S$ which corresponds to the subalgebra
	$\A_{L}:=\lan m(L,X) \ran$, the smallest norm closed $S$-invariant unital subalgebra of
	$C(S)$ which contains the family
	$$
	\{m(f,x)\colon S \to \R, \ s \mapsto f(sx)\}_{f \in L, \ x \in X}.
	$$
	\item
	Let $q\colon X_1 \to X_2$ be a continuous onto $S$-map between compact
	$S$-spaces.
	There exists a unique continuous onto semigroup homomorphism
	$Q\colon E(X_1)\to E(X_2)$ such that $Q\circ j_{X_1}=j_{X_2}$.
	Moreover, $Q(p)\circ q=q\circ p$ for every $p\in E(X_1)$.
	\item Let $Y$ be a closed $S$-subspace of a compact %
	$S$-system $X$.
	The %
	map $$r_X\colon E(X) \to E(Y), \ p \mapsto p|_Y$$
	is the unique continuous onto semigroup homomorphism such that $r_X \circ j_X
	=j_Y$.
	\item
	Let $\a\colon S\to P$ be a right topological semigroup compactification
	of a monoid $S$. Then $E(S,P)$ is naturally isomorphic to $P$.
	More generally, for an arbitrary semigroup $S$ we have
	$E(S,P^1)\cong P$, where $sx=\a(s)x$ for $x\in P^1$.
	\item If $X$ is compact metrizable then $E(X)$ and $j(S)$ are separable.
	\een
\end{lem}
\begin{proof}
	(1) The continuous functions $p\mapsto f(px)$, $f\in L$, $x\in X$,
	separate the points of $E(X)$. Their pullbacks under $j$ are the
	coefficients $m(f,x)$. Now apply the Stone--Weierstrass theorem.

	(2) For $p\in E(X_1)$ choose a net $j_{X_1}(s_i)\to p$. Then
	$j_{X_2}(s_i)(qx)=q(s_i x)\to q(px)$ for every $x\in X_1$.
	Thus $Q(p)(qx):=q(px)$ is well defined and $j_{X_2}(s_i)\to Q(p)$.
	The formula shows that $Q$ is continuous and multiplicative.
	Since $Q\circ j_{X_1}=j_{X_2}$, compactness and density give
	surjectivity and uniqueness.

	(3) Each $p\in E(X)$ maps $Y$ into $Y$ by closedness and invariance.
	Restriction is a continuous homomorphism taking $j_X(s)$ to $j_Y(s)$.
	As in (2), its image is $E(Y)$ and it is unique.

	(4) If $S$ is a monoid, $\a(e)$ is the identity of $P$ by density of
	$\a(S)$ and continuity of both translations by $\a(e)$. Thus $P^1=P$.
	In general, consider $P\to (P^1)^{P^1}$, $p\mapsto\lambda_p$,
	where $\lambda_p(x)=px$. This homomorphism is continuous by right
	topologicality and injective since $\lambda_p(1_{P^1})=p$.
	By compactness of $P$ and density of $\a(S)$, its image is $E(S,P^1)$.

	(5) Since $X$ is a metrizable compactum, $C(X,X)$ is separable and metrizable in the compact-open topology. Then $j(S) \subset C(X,X)$
	is separable (and metrizable) in the same topology. Hence, the dense subset $j(S) \subset E(X)$ is separable in the pointwise topology.
	This implies that $E(X)$ is separable.
\end{proof}

\begin{remark} \label{r:env=crtadm}
	Every enveloping semigroup $E(S,X)$ is a compact admissible right
	topological semigroup. Conversely, every compact admissible right
	topological semigroup $P$ is naturally isomorphic to $E(\Lambda(P),P^1)$
	by Lemma~\ref{l:Env-all}(4). If $P$ is a monoid we can take $P$ itself
	as the phase space. In general the left translations on $P$ need
	not distinguish its elements. For instance, if $pq=q$ for all $p,q$
	in a two-point discrete semigroup $P$, then $E(P,P)$ is a singleton.
\end{remark}

\begin{exer} \label{e:2casc}
	Let $S:=\Z\cup\{-\infty,+\infty\}$ be the two-point compactification of $\Z$
	with the order topology. Extend addition on $\Z$ by putting
	$n+t=t+n=t$ and $s+t=t$ for $n\in\Z$ and $s,t\in\{-\infty,+\infty\}$.
	Show the following.
	\ben
	\item $(S,+)$ is a noncommutative compact right topological semigroup having dense topological centre $\Lambda(S)=\Z$.
	\item $S$ is topologically isomorphic to the \emph{enveloping semigroup} of the invertible cascade $(\Z,[0,1])$ generated by the homeomorphism $\sigma \colon  [0,1] \to [0,1], \sigma(x)=x^2$. %
	\een
\end{exer}

Recall the following well-known construction.

\begin{defin} \label{d:Bern} (generalized Bernoulli shift system)

	For every discrete group $G$ consider the compact space $\{0,1\}^G$ and the naturally defined continuous action
	$$
	G \times \{0,1\}^G \to \{0,1\}^G, \ \ \ (gf)(x):=f(xg).
	$$
	If $G=\Z$ then we get the usual \textit{Bernoulli shift system}.
\end{defin}

\begin{prop} \label{p:envBern}
	Let $G$ be a discrete group. The map
	$q\colon\beta G\to E(G,\{0,1\}^G)$ of Remark~\ref{r:env1}
	is a topological isomorphism of right topological semigroups.
\end{prop}
\begin{proof}
	For $A\subseteq G$ put $f_A=\mathbf{1}_A$ and let $u(f)=f(e)$ on
	$\{0,1\}^G$. Then $m(u,f_A)(g)=u(gf_A)=f_A(g)=\mathbf{1}_A(g)$.
	By Lemma~\ref{l:Env-all}(1) the algebra of the Ellis compactification
	contains all characteristic functions. Since finite-valued functions
	are uniformly dense in $\ell_\infty(G)$, this algebra is $\ell_\infty(G)$.
\end{proof}

The same proof works for every discrete monoid.
Glasner proved the result for countably infinite abelian groups
\cite[Lemma~4.1]{GlEnvOld}. For a more general semigroup result see
Hindman and Strauss \cite[Theorem~19.15]{HindStr12}.

\sk
\subsection{Enveloping semigroup characterizations of dynamical systems}
\label{s:env}

For a compact $S$-system $X$ consider the following questions
about its enveloping semigroup $E=E(S,X)$.
	\ben
	\item When is $E$ metrizable, first countable or Fr\'echet--Urysohn?
	\item When are all the maps $p\colon X\to X$, $p\in E$, continuous,
		or at least fragmented?
	\een

\phantomsection\label{ex:common-Ellis}
\nt\textbf{Example.} %
The same Ellis compactification can arise from two systems with quite
different continuity properties. In Example~\ref{ex:two-sequences},
give $G=\bigoplus_{n\in\N}\Z/2\Z$ the discrete
topology. Let $X$ be the disjoint union of two convergent sequences
$a_n\to a$ and $b_n\to b$. The $n$-th generator interchanges $a_n,b_n$
and fixes all other points.

For $A\subseteq\N$ let $p_A$ interchange precisely the pairs with $n\in A$
and fix $a,b$. The map $2^\N\to X^X$, $A\mapsto p_A$, is a continuous
injection, and composition corresponds to symmetric difference.
The finite subsets are dense in $2^\N$, so $E(G,X)\cong 2^\N$ as a
compact metrizable topological group. Yet for every infinite $A$ the
map $p_A$ is discontinuous at both $a$ and $b$, as is seen by taking
$n\to\infty$ in $A$. Thus the system is distal and HNS but is not WAP
by Theorem~\ref{t:E} below. In particular, the point transitivity
assumption in part~(4) cannot be omitted. On the other hand, the same
dense inclusion $G\to 2^\N$ is the Ellis compactification of the
equicontinuous action of $G$ on $2^\N$ by translations.

\sk
We collect some characterizations, several of which will be revisited
below. See also \cite{Gl-env} and \cite[Theorem~4.18]{GM-survey14}.

\begin{thm} \label{t:E}
	Let $X$ be a compact $S$-system and $E=E(S,X)$. In (1) and (5)
	assume that $S=G$ is a group.
	\ben
	\item
	$(G,X)$ is equicontinuous (equivalently, AP) iff $E$ is a group
	of continuous maps.
	\item
	$X$ is distal iff $E$ is a group in the algebraic sense
	(Ellis \cite[Theorem~1]{Ellis58} for group actions).
	\item
	$X$ is WAP iff every $p\in E$ is a continuous map $X\to X$
	(Ellis and Nerurkar \cite[Proposition~II.2]{ElNer} for group actions).
	\item
	If $(S,X)$ is point transitive, then $E$ is a semitopological
	semigroup iff $X$ is WAP, and $E$ is a topological semigroup iff
	$X$ is AP.
	\item (Akin--Auslander--Berg \cite{AAB98}, see also
	\cite[Theorem~5.11]{GM-hns06})
	If $X$ is metrizable, then $(G,X)$ is almost equicontinuous iff
	there exists a dense $G_\delta$ subset $X_0\subseteq X$ such that
each restriction $p|_{X_0}\colon X_0\to X$, $p\in E$, is continuous.

	\item
	$X$ is HNS iff $E$ is a fragmented family of maps $X\to X$,
	or equivalently, iff $j(S)$ is a fragmented family \cite[Theorem~14.5]{GM-hns06}.
	If $X$ is metrizable, then $X$ is HNS iff $E$ is metrizable
	\cite[Theorems~1.1 and~1.2]{GMU08}.
	\item
	$X$ is tame iff every $p\in E$ is a fragmented map $X\to X$
	\cite{GM-rose12}. If $X$ is metrizable, then $X$ is tame iff
	every $p\in E$ is of Baire class~$1$ \cite[Theorem~6.3]{GMU08}.
	\item
	If $E$ is Fr\'echet--Urysohn, then $X$ is tame
	\cite[Theorem~6.19]{GM-AffComp13}. For metrizable $X$ the converse
	also holds \cite[Theorem~3.2]{GM-hns06}.
	\een
\end{thm}
\begin{proof}
	(1) For an equicontinuous action, the Ascoli theorem shows that
	$E$ consists of continuous maps and that pointwise and uniform
	convergence coincide on $E$. Composition on $E$ is then jointly
	continuous. If $j(g_i)\to p$, take a convergent subnet of
	$j(g_i^{-1})$. Its limit is an inverse of $p$. Conversely, if $E$
	is a group of continuous maps, it is a compact semitopological group.
	Its action on $X$ is separately continuous, hence jointly continuous
	by Remark~\ref{r:comp}(1). Compactness of $E$ gives equicontinuity.

	(2) For $x,y\in X$ the orbit closure of $(x,y)$ is
	$\{(px,py):p\in E\}$. Thus distality is equivalent to injectivity
	of every $p\in E$. In this case the compact subsemigroup $Ep$
	contains an idempotent $qp$ by the Ellis--Numakura lemma (Exercise~\ref{ex:Ellis-Numakura}).
	An injective idempotent is $id_X$, so $qp=id_X$. Then $pq$ is
	also an injective idempotent and $pq=id_X$. The converse is clear
	since $id_X\in E$.

	(3) For every $f\in C(X)$ we have
	$\operatorname{cl}_p(fS)=fE=\{f\circ p:p\in E\}$. Apply
	Grothendieck's criterion (Fact~\ref{f:GrothDLP}(2) and
	Definition~\ref{d:WAP}) and use the fact that $C(X)$ determines
	the topology of $X$.

(4) The WAP assertion follows from (3) and Exercise~\ref{ex:ellis-center}
below. If $Sx_0$ is dense in $X$, then $\pi\colon E\to X$, $q\mapsto qx_0$,
is onto. Joint continuity of multiplication on $E$ passes to the action
on $X$ since $id_E\times\pi$ is a quotient map and $p\pi(q)=\pi(pq)$.
Compactness of $E$ gives equicontinuity. The converse follows from
the Ascoli argument in (1).

	For (5) see \cite[Theorem~5.11]{GM-hns06}. For (6)--(8) the
	separately continuous semigroup case is treated in
	\cite[Sections~6.3--6.5]{GM-AffComp13}. See also
	Lemma~\ref{d:HNS} and Theorems~\ref{t:GMUnew}, \ref{t:EnvTame},
	\ref{t:FrechetE} and~\ref{D-BFT} below.
\end{proof}

\begin{remark} \label{r:AE-monoids}
Theorem~\ref{t:E}(5) holds also for semitopological monoids $S$.
In fact, we can even require each $p\in E$ to be continuous at every
point of $X_0$ as a map on $X$.

Indeed, for a compatible metric $d$, the points of equicontinuity
form a $G_\delta$ set (intersect over $n\ge1$ the unions of the open
sets $U$ with $\sup_{s\in S}\operatorname{diam}(sU)<1/n$).
At these points the equicontinuity estimates pass to pointwise limits.
Conversely, $X_0$ is completely metrizable and the evaluation
$X_0\times E\to X$ is separately continuous. By Namioka's theorem
\cite[Theorem~1.2]{Na-jct} it is jointly continuous at every point of
$D\times E$ for some dense $G_\delta$ subset $D$ of $X_0$. For $x\in D$
and $\varepsilon>0$, compactness of $E$ gives a neighborhood $U$ of $x$
in $X$ with $d(sx,sy)<\varepsilon/2$ for all $s\in S$ and $y\in U\cap X_0$.
Taking $U$ open, density and continuity of each $s$ give
$d(sx,sy)\le\varepsilon/2$ throughout $U$. Thus every point of $D$
is a point of equicontinuity of $X$.
\end{remark}

\begin{exer} \label{ex:ellis-center}
Let $E=E(S,X)$. Show that $p\in E$ belongs to the topological center
$\Lambda(E)$ iff $p|_{\overline{Sx}}$ is continuous for every $x\in X$.
Deduce that for commutative $S$ the topological and algebraic centers
of $E$ coincide.
\end{exer}

The following result \cite[Proposition~1.2]{GM-TC} generalizes
\cite[Proposition~2]{Bourg78}.

\begin{prop}\label{countable}
	Let $X$ be a set, $(Y,d)$  a metric space,
	and $E \subset Y^X$ a compact subspace in the pointwise topology.
	The following conditions are equivalent:
	\begin{enumerate}
		\item a point $p \in E$ admits a countable local basis in $E$;
		\item there is a countable set $C \subset X$ which determines $p$
		in $E$,
		meaning that for
		any given $q \in E$, the condition $q(c) =p(c)$ for all $c \in C$ implies that $q(x)=p(x)$ for every $x \in X$.
	\end{enumerate}
\end{prop}
\begin{proof}
	We note that the following collection of subsets  forms
	a basis for the topology at a point $p \in E$:
	\begin{equation}\label{basis}
		V(x_1, x_2, \dots, x_n; \ep) =
		\{q \in E : d(px_i, qx_i) < \ep; \  1\leq i \leq n\},
	\end{equation}
	with $\{x_1, x_2, \dots, x_n\}$ a finite subset of $X$ and $\ep >0$.

	Assume that $p$ has a countable local basis. Refine each of its
	members to a neighbourhood of the form~\eqref{basis}. The union $C$
	of the corresponding finite sets is countable. Any $q\in E$ agreeing
	with $p$ on $C$ belongs to every neighbourhood of $p$, so $q=p$.

	Conversely, suppose that a countable set $C$ determines $p$.
	Let $r_C\colon E\to Y^C$ be the restriction map. For every open
	neighbourhood $U$ of $p$, the set $r_C(E\setminus U)$ is compact
	by compactness of $E$ and misses $r_C(p)$. Thus the inverse images
	of a countable local basis at $r_C(p)$ in the metrizable space $Y^C$
	form a local basis at $p$ in $E$.
\end{proof}

\begin{remark} \label{r:determ} \cite[Remarks~1.3 and~1.4]{GM-TC}
	\begin{enumerate}
		\item If $X$ is a compact metrizable WAP $S$-system, then every
		$p\in E(S,X)$ is continuous by Theorem~\ref{t:E}(3). Thus any
		countable dense subset of $X$ determines every $p\in E(S,X)$,
		and $E(S,X)$ is metrizable by (3) below.

		\item For an equicontinuous $G$-system $X$, the group $E=E(G,X)$
		is a compact topological group by Theorems~\ref{t:E}(1) and~\ref{Ellis}.
		If $x_0$ has dense orbit, evaluation at $x_0$ identifies $X$ with
		$E/H$, where $H$ is the closed stabilizer of $x_0$ in $E$.
		If, in addition, $G$ is abelian, then so is $E$ by density of $j(G)$.
		Every member of $H$ fixes the dense orbit $Gx_0$ pointwise, so
		$H$ is trivial. Thus $X$ is identified with $E$ and any single
		point of $X$ determines every $p\in E$.

		\item Let $X$ be a compact metrizable $S$-system. Then $X$ is HNS
		iff $E(X)$ is metrizable (Theorem~\ref{t:GMUnew}). This is also
		equivalent to the existence of
		\emph{a single countable set} $C\subseteq X$ determining every $p\in E(X)$.
		Indeed, such a $C$ gives a topological embedding $E(X)\to X^C$,
		$p\mapsto p|_C$. Conversely, if $E(X)$ is metrizable, its basis of
		cylindrical open sets has a countable subfamily which is still a basis.
		Take the union of the finite sets of coordinates defining its members.

		Allowing $C$ to depend on $p$ gives precisely first countability
		of $E(X)$ by Proposition~\ref{countable}. For a first countable
		nonmetrizable example see Example~\ref{ex:Helly} below.
		The metrizability assumption on $X$ is essential for the implication
		from a common determining set to metrizability of $E(X)$. For the
		translation action of a nonmetrizable compact group on itself, a single
		point suffices, while the enveloping semigroup is the group itself.
	\end{enumerate}

\end{remark}

\sk
\section{Grothendieck's DLP property, reflexive spaces and WAP}
\label{s:Groth-DLP}

Let $F,X$ be sets, $Y$ a Hausdorff space and $w\colon F\times X\to Y$
a mapping. We say that $w$ has the \emph{Double Limit Property} (DLP)%
\index[t]{double limit property} if
\[
	\lim_n\lim_m w(f_n,x_m)=\lim_m\lim_n w(f_n,x_m)
\]
for every pair of sequences $(f_n)$ in $F$ and $(x_m)$ in $X$ for which
both iterated limits exist. For $F\subseteq Y^X$ we say that $F$ has
the DLP on $X$ if the evaluation map $(f,x)\mapsto f(x)$ has the DLP.

\begin{fact} \label{f:GrothDLP} (Grothendieck
	\cite[Theorems~5 and~6]{Groth52}, see also \cite[Theorem~A4]{BJM})
	\ben
		\item Let $X$ be a topological space and $X_0$ a dense subset of $X$.
		A subset $A$ of the Banach space $C(X)$ is relatively weakly compact
		iff $A$ is norm bounded and has the DLP on $X_0$.
		\item Let $X$ be compact and $A\subseteq C(X)$ norm bounded.
		Then $A$ has the DLP on $X$ iff $\operatorname{cl}_p(A)\subseteq C(X)$,
		where the closure is taken in $\R^X$. In particular, a norm bounded
		subset of $C(X)$ is weakly compact iff it is pointwise compact.
	\een
\end{fact}

The boundedness assumption in the last assertion is essential. On the
one-point compactification $X=\N\cup\{\infty\}$ of $\N$ the sequence
$n\ch_{\{n\}}$ converges pointwise to $\0$. Together with its limit it
forms a pointwise compact, norm unbounded subset of $C(X)$.

\begin{fact} \label{f:DLPinBan}
	Let $A$ be a \emph{bounded} subset of a Banach space $V$.
	For the canonical pairing $(v,\varphi)\mapsto\varphi(v)$ the following
	conditions are equivalent (see \cite[Theorem~7(b)]{Groth52} and
	\cite[Theorem~A5]{BJM}).
	\ben
		\item $A$ is relatively weakly compact in $V$.
		\item $A$ has the DLP on $B_{V^*}$.
		\item $A$ has the DLP on every bounded subset of $V^*$.
	\een
	Moreover, in (2) one may replace $B_{V^*}$ by any \emph{norming}
	subset $D\subseteq B_{V^*}$, i.e.,
	$\|v\|=\sup_{\varphi\in D}|\varphi(v)|$ for every $v\in V$.
\end{fact}
\begin{proof}
	Give $D$ the discrete topology. The map $J\colon V\to\ell_\infty(D)$,
	$J(v)(\varphi)=\varphi(v)$, is a linear isometry. By the Hahn--Banach
	theorem, $J(V)$ is weakly closed and $J$ is a weak homeomorphism
	onto its range. Apply Fact~\ref{f:GrothDLP}(1) to
	$J(A)\subseteq C(D)=\ell_\infty(D)$. This proves the equivalence of
	(1) and (2) for every such $D$, including $B_{V^*}$. The equivalence
	of (2) and (3) follows by rescaling.
\end{proof}

In particular, one can take $D=\operatorname{ext}(B_{V^*})$ by the
Krein--Milman theorem (cf.~\cite[Corollary~1 to Theorem~7]{Groth52}).

Boundedness in Fact~\ref{f:DLPinBan} cannot be omitted. Take $A=V=\R$.
Multiplication on $\R$ has the DLP. Indeed, unless one of the two
sequences is identically zero, the existence of both iterated limits
of $a_nb_m$ in $\R$ forces both sequences to converge.

\begin{fact} \label{f:ReflChar} \cite[Theorem~1.3]{GM-Event-tame16}
	For a Banach space $V$ the following are equivalent.
	\ben
	\item $V$ is reflexive.
	\item $B_V$ has the DLP on $B_{V^*}$.
	\item Every bounded subset of $V$ has the DLP on every bounded subset of $V^*$.
	\item $B_V$ is weakly compact.
	\een
\end{fact}
\begin{proof}
	The unit ball $B_V$ is weakly closed and is weakly compact iff
	$V$ is reflexive. Now apply Fact~\ref{f:DLPinBan} to $B_V$ and
	rescale bounded subsets of $V$.
\end{proof}

Let $X$ be an $S$-space with a separately continuous action. For $f\in C(X)$
consider its orbit $fS=\{fs:s\in S\}$, where $(fs)(x)=f(sx)$.
Since $\|fs\|\leq\|f\|$, the pointwise closure
$\operatorname{cl}_p(fS)$ in $\R^X$ is compact. Various degrees of
smallness of this compactum lead to a natural hierarchy of functions.

We say that $f$ is \emph{almost periodic} (AP), and write $f\in\AP(X)$,
if $fS$ is relatively norm compact in $C(X)$. Equivalently,
$\operatorname{cl}_p(fS)$ is a norm compact subset of $C(X)$, since on
a norm compact set the norm and pointwise topologies coincide.

\begin{defin} \label{d:WAP}
	(See \cite[Definition~2.3 and Facts~2.4--2.6]{Me-FRepres03}.)
	\ben
	\item A function $f\in C(X)$ is \emph{weakly almost periodic} (WAP),
	notation $f\in\WAP(X)$, if one of the following equivalent conditions
	holds.
	\ben
\item $fS$ is relatively weakly compact in $C(X)$.
		\item $fS$ has the DLP on $X$.
	\een
	For compact $X$ these conditions are also equivalent to
	$\operatorname{cl}_p(fS)\subseteq C(X)$.
	\item A compact $S$-space $X$ is said to be WAP if one of the
	following equivalent conditions holds.
	\ben
		\item Every $p\in E(S,X)$ is a continuous map $X\to X$.
		\item $\WAP(X)=C(X)$.
	\een
	\een
\end{defin}

For (1) apply Fact~\ref{f:GrothDLP}. For (2) use
$\operatorname{cl}_p(fS)=\{f\circ p:p\in E(S,X)\}$ and the fact that
$C(X)$ determines the topology of the compactum $X$
(Theorem~\ref{t:E}(3), see also Ellis and Nerurkar
\cite[Proposition~II.2]{ElNer} for group actions).

\begin{remark} \label{r:JCont2}
	Let $X$ be a compact $S$-system. If $X$ is WAP, then the action
	$S\times X\to X$ has the DLP. Indeed, two distinct iterated limits
	in $X$ could be separated by a function $f\in C(X)$, contrary to
	the DLP of $fS$.

	The converse holds if $X$ is sequentially compact, in particular
	if $X$ is metrizable \cite[Remark~1.2]{GM-Event-tame16}.
	Suppose that the action has the DLP. Let $f\in C(X)$ and suppose
	that both iterated limits of $f(s_nx_m)$ exist. Passing to a
	subsequence, assume that $x_m\to x$. By a diagonal selection in $n$
	we may assume that $s_nx\to y$ and $s_nx_m\to y_m$ for every $m$.
	Passing to a further subsequence in $m$, assume that $y_m\to z$.
	Since each $s_n$ acts continuously, the DLP of the action gives
	\[
		y=\lim_n\lim_m s_nx_m=\lim_m\lim_n s_nx_m=z.
	\]
	The original scalar iterated limits are $f(y)$ and $f(z)$,
	respectively. Thus $f\in\WAP(X)$.
\end{remark}

\nt\textbf{Example.}\enspace
Compactness alone does not suffice for the converse. Consider the
translation action of the discrete group $\Z$ on $X=\beta\Z$.
Every convergent sequence in $\beta\Z$ is eventually constant.
Otherwise, using the clopen basis, choose successively a subsequence
in pairwise disjoint clopen sets $U_k$ missing the limit. The continuous
extension of $\ch_{\Z\cap\bigcup_k U_{2k}}$ takes the values $1$ and $0$
alternately on this subsequence, a contradiction.

If both iterated limits of $s_nx_m$ exist, convergence of the first row
implies convergence of $(x_m)$ since $s_1$ acts by a homeomorphism.
Thus $(x_m)$ is eventually constant and the two limits coincide.
Yet for the continuous extension $f$ of $\ch_{\Z_{\geq 0}}$ we have
$\lim_n\lim_m f(m-n)=1$ and $\lim_m\lim_n f(m-n)=0$, so $X$ is not WAP.
The same calculation shows that $f|_{\Z}$ is not WAP, although on the
discrete space $\Z$ its entire pointwise orbit closure consists of
continuous functions. This explains the compactness assumption in
Definition~\ref{d:WAP}(1).

\sk
For every $S$-space $X$ the algebras $\AP(X)$ and $\WAP(X)$ are
norm closed, unital and $S$-invariant. For the WAP case see
\cite[pp.~503--505]{Me-FRepres03}. Moreover,
\[
	\AP(X)\subseteq\RUC(X),\qquad
	\WAP(X)\subseteq\mathrm{WRUC}(X)\subseteq\mathrm{RMC}(X).
\]
Indeed, the orbit map $s\mapsto fs$ is pointwise continuous. On the
norm compact closure of an AP orbit the pointwise and norm topologies
coincide. Similarly, on the weakly compact closure of a WAP orbit the
pointwise and weak topologies coincide
\cite[Fact~2.7]{Me-FRepres03}. See also Definition~\ref{d:wruc}
and Lemma~\ref{l:classes}(1).

The corresponding Gelfand compactifications
$u_{ap}\colon X\to X^{\AP}$ and $u_{wap}\colon X\to X^{\WAP}$
are the universal AP and WAP $S$-compactifications, respectively.
The action on $X^{\AP}$ is jointly continuous. For $X^{\WAP}$ we
require only separate continuity.
Thus $\AP(X)$ and $\WAP(X)$ consist precisely of the functions coming
from AP and WAP $S$-compactifications, respectively
(Definition~\ref{d:coming1}). For compact $X$, the equality
$C(X)=\AP(X)$ is equivalent to equicontinuity of the action by the
Ascoli theorem, and $X^{\AP}$ is the maximal equicontinuous factor of $X$.

For the left regular action of $S$ on itself, $S\to S^{\WAP}$ is the
universal semitopological semigroup compactification. Note that the
left and right WAP functions on $S$ coincide by the symmetry of the
DLP for $(s,t)\mapsto f(st)$ \cite[Proposition~7]{Groth52}.
For a topological group $G$ the universal AP compactification is the
classical \emph{Bohr compactification}\index{compactification!Bohr}
$b\colon G\to bG$, where $bG$ is a compact topological group.

For a separately continuous action of a semitopological group $G$ on $X$ we even have
$\WAP(X)\subseteq\RUC(X)$ (Theorem~\ref{c-waplight}), so the action
of $G$ on $X^{\WAP}$ is jointly continuous. The following example
shows that this need not hold for monoids.

\sk
\nt\textbf{Example.}\enspace
Let $S=\{e,0\}\cup\{s_n:n\in\N\}$, where $s_n\to0$ and all points
except $0$ are isolated. Let $e$ be the identity and put $st=0$ whenever
$s,t\ne e$.
Then $S$ is a compact metrizable topological monoid.
Let $X$ consist of a convergent sequence $x_n\to a$ and an isolated
point $b$. Let $0$ act as the constant map with value $a$, and let
$s_n$ send $x_n$ to $b$ and every other point to $a$. This defines a
separately continuous action. Since $S$ is compact, $E(S,X)=j_X(S)$,
so $X$ is WAP. However, $s_nx_n=b$ while $0a=a$. In fact,
for $f=\ch_{\{b\}}$ we have $\|fs_n-f\circ\lambda_0\|=1$ for every $n$,
so $f\notin\RUC(X)$.

For the relation between the WAP property of $X$ and separate continuity
of multiplication on $E(S,X)$ see Theorem~\ref{t:E}(3)--(4).

\sk
\section{Matrix coefficients and other related functions}
\label{s:canonical-r}

Let $S$ be a semitopological monoid and let $h\colon S\to L(V,V)$
be a co-homomorphism of monoids. Denote the corresponding right
action by $V\times S\to V$, $(v,s)\mapsto vs:=h(s)(v)$.
For any given pair of vectors $v \in V$ and $\psi \in V^*$, we have
a canonically associated function
$$m_{v, \psi} \colon S \to \R, \hskip 0.3cm s \mapsto
\langle vs,\psi \rangle=\langle v, s \psi \rangle$$
\begin{equation*}
	\xymatrix {
		S \ar[d]_{h} \ar[r]^{m_{v,\psi}} & \R  \\
		L(V,V) \ar[r]^{\tilde{v}} & V \ar[u]^{\psi}}
\end{equation*}
Following \cite[p.~258]{BJM} we call it a \emph{(generalized) matrix
coefficient}.
We write $m_{v,\psi}\in m(V,V^*)$. More generally, for a bilinear
mapping $b\colon V\times W\to\R$ and compatible linear right and
left actions of $S$ on $V$ and $W$, respectively, we put
$m_{v,w}(s)=b(vs,w)=b(v,sw)$. The last equality expresses
compatibility.

\begin{remark} \label{r:matrix-entry}
	In order to justify the name "matrix coefficient" note the following.
	For $V=\R^n$ (rows $1 \times n$) consider $V^*$ (columns $n \times 1$) and $v=e_i \in V$ and $\psi=e_j^t \in V^*$ taken from the standard basis.
	Then for a matrix $A=(a_{ij})_{n \times n}$ we have
	$$a_{ij}=\langle e_i \cdot A, e_j^t \rangle=e_i \cdot A \cdot e_j^t.$$
\end{remark}

\begin{exer} \label{exe:w-cont}
	Let $h\colon  S \to \Theta(V)$ be a co-homomorphism. TFAE
	\ben
	\item $h$ is weakly continuous;
	\item The action $S \times B^* \to B^*$ is separately continuous (where $B^*:=(B^*,w^*)$);
	\item Every \emph{matrix coefficient} $m_{v,\psi} \colon S \to \R, \ s \mapsto \langle vs,\psi \rangle$ is continuous for any $(v,\psi) \in V \times V^*$.
	\een
\end{exer}

One classical example is furnished by continuous unitary
representations of a topological group $G$. We use real Hilbert
spaces here, with orthogonal operators, and identify $H^*$ with $H$
by the Riesz theorem. The corresponding coefficients are
\emph{Fourier--Stieltjes functions}. Taking the same vector in both
places gives a continuous positive definite function. Conversely,
every continuous real-valued positive definite function on $G$
arises in this way by the Gelfand--Naimark--Segal construction.

It is a classical observation, going back at least to Eberlein,
that the coefficients of every weakly continuous uniformly bounded
representation of $G$ on a reflexive space are WAP. The converse
for co-representations holds even for semitopological monoids
\cite[Theorem~5.1]{Me-FRepres03}. See also Theorem~\ref{t:matTame}.

More generally, we study the matrix coefficients associated with
a given class of representations.
In the Asplund case this leads to \emph{Asplund functions} and in
the Rosenthal case to \emph{tame functions}
\cite[Theorem~6.7]{GM-rose12}. The corresponding systems for a
single continuous self-map were originally called \emph{regular}
by K\"ohler \cite[p.~186]{Ko}. Later we also consider strongly
uniformly continuous (SUC) functions.

\begin{exer} \label{e:matrixPROP}
Let $h_i\colon S\to\Theta(V_i)$, $i\in\{1,2\}$, be co-homomorphisms
and let $V:=V_1\oplus V_2$ be the $l_2$-sum of the Banach spaces.
	 \begin{enumerate}
\item The direct sum $h\colon S\to\Theta(V)$ defined by
$h(s)(v_1\oplus v_2)=h_1(s)v_1\oplus h_2(s)v_2$ is a co-homomorphism.
	 	\item $h$ is weakly continuous if and only if $h_1, h_2$ are weakly continuous;
	 	\item  $
	 	c_1 m(v_1,\psi_1)+c_2 m(v_2,\psi_2)=m(c_1 v_1\oplus c_2 v_2, \psi_1 \oplus \psi_2)
	 	$
	 	 for every $c_i \in \R, \ v_i \in V_i, \ \psi_i \in V_i^*$.
	 \end{enumerate}
\end{exer}

About infinite $l_2$-sums see below Lemma \ref{l:sum}.

 \sk

It is relatively elementary to characterize RUC and WRUC  functions as matrix coefficients of Banach representations (Theorem \ref{Tel2}).

\subsection{$\RUC$ and $\mathrm{WRUC}$ functions as matrix coefficients}
\label{s:matrix3}

Let $h\colon S \to \Theta(V)$ be a co-homomorphism of monoids.
We say that a vector $v \in V$ is \textit{norm (weak) continuous} if
the corresponding orbit map $\tilde{v} \colon S \to V, \tilde{v}(s)=vs$ is norm (weak) continuous.
Similarly one can define a \textit{norm (weak-star)
$S$-continuous} vector $\psi \in V^*$ (with respect to the dual
representation of $S$ on $V^*$).

	A vector $v$ is said to be a WAP vector for $h$ if the orbit $vS$ is
	relatively weakly compact
	in $V$ (meaning that the weak closure of $vS$ is weakly compact). If $V$ is reflexive then every $v \in V$ is WAP.
	If $vS$ is relatively norm-compact then we say that $v$ is AP.

\begin{lem} \label{introversion} (cf.~\cite[Fact~3.5]{Me-FRepres03})
Let $h\colon S\to L(V,V)$ be a weakly continuous co-homomorphism
with norm bounded range.

	\ben
	\item for every $v \in V$ the following \textbf{right introversion} map
	$$
	R_v\colon V^* \to C(S), \ \ R_v(\psi)=m(v,\psi)
	$$
	is a well defined linear bounded weak$^*$-pointwise continuous $S$-map between left $S$-actions.
\item
for every $\psi \in V^*$ the \textbf{left introversion} map
$$L_{\psi}\colon V \to C(S), \ \ L_{\psi}(v)=m(v,\psi)$$
is a well defined linear bounded weak-pointwise continuous $S$-map between right $S$-actions.

\item For a norm continuous vector $v$ we have $m_{v,\psi}\in\RUC(S)$.
For a weakly continuous $v$ we have $m_{v,\psi}\in\mathrm{WRUC}(S)$.
If $\psi$ is norm continuous then $m_{v,\psi}\in\LUC(S)$.
\item If $v$ is a WAP vector for $h$ (e.g., if $V$ is reflexive)
then $m_{v,\psi}\in\WAP(S)$.
\item If $v$ is an AP vector for $h$ then $m_{v,\psi}\in\AP(S)$.
	\een
\end{lem}
\begin{proof}
Put $M=\sup_{s\in S}\|h(s)\|$. Every coefficient is continuous and
$\|m_{v,\psi}\|_\infty\leq M\|v\|\|\psi\|$.
Evaluation at $s$ gives $\langle vs,\psi\rangle=\langle v,s\psi\rangle$,
which proves the asserted pointwise continuity of both operators.
Moreover,
\[
 L_\psi(vs)=L_\psi(v)s,\qquad R_v(s\psi)=sR_v(\psi).
\]
Bounded linear operators are both norm-to-norm and weak-to-weak
continuous. Thus (3) follows by applying $L_\psi$ and $R_v$ to
the corresponding orbit maps. For (4) and (5) use
$m_{v,\psi}S=L_\psi(vS)$.
\end{proof}

For an $S$-space $X$ with a separately continuous action, consider
the regular co-homomorphism on $V=C(X)$ given by $h(s)f=L_sf=fs$,
where $(fs)(x)=f(sx)$. Our notation reflects the right action on
functions since $(fs)t=f(st)$. The evaluation map
$\a\colon X\to V^*$, $\a(x)=\delta_x$, is equivariant.
By Definitions~\ref{d:ruc} and~\ref{d:wruc}, $f\in\RUC(X)$
(respectively, $f\in\mathrm{WRUC}(X)$) iff the orbit map
$s\mapsto fs$ into $C(X)$ is norm (respectively, weakly) continuous.

\begin{exer} \label{exe:WRUC}
Let $X$ be an $S$-space with a separately continuous action.
Show that $\RUC(X)$ and $\mathrm{WRUC}(X)$ are norm closed,
$S$-invariant unital linear subspaces of $C(X)$ and that the
regular co-homomorphism restricts to a strongly continuous one
on $\RUC(X)$ and a weakly continuous one on $\mathrm{WRUC}(X)$.
Furthermore, $\RUC(X)$ is a Banach subalgebra of $C(X)$.
\end{exer}

In the particular case of the left action of $S$ on itself $X:=S$ we write simply $\mathrm{RUC}(S)$ and $\mathrm{WRUC}(S)$.
If $X:=G$ is a topological group with the left action on itself then $\mathrm{RUC}(G)$
is the usual algebra of right uniformly continuous functions on $G$.
By a theorem of Rao and Witz, $\mathrm{WRUC}(S)$ is the largest
left introverted linear subspace of $C(S)$
(see \cite[pp.~492--493]{Milnes73}, \cite{BJMo} and Definition~\ref{def-day}).

\begin{exer} \label{r:actions}
Let $X$ be a separately continuous $S$-system.
\ben
\item Let $V\subseteq\mathrm{WRUC}(X)$ be an $S$-invariant linear
subspace with the inherited supremum norm. Show that the regular
co-homomorphism on $V$ is weakly continuous and the evaluation map
$\a(x)=\delta_x|_V$ induces a separately continuous compactification
$\a\colon X\to Y:=\operatorname{cl}_{w^*}\a(X)\subseteq B_{V^*}$.
The action on $Y$ is jointly continuous iff $V\subseteq\RUC(X)$.

\item If $X$ is compact and the action is jointly continuous, then
$C(X)=\RUC(X)$ by Lemma~\ref{f-c=r}. Deduce that the regular
representation of $(S,X)$ on $C(X)$ is proper and strongly continuous.
	\een
\end{exer}

\begin{lem} \label{comesEb} (Restriction operator)
\cite[Fact~3.6]{Me-FRepres03}
Let $V$ be a Banach space, $h\colon S\to\Theta(V)$ a co-homomorphism
and $\a\colon X\to B_{V^*}$ a weak-star continuous equivariant map.
We impose no continuity assumption on $h$.
	\begin{itemize}
		\item [(i)]
		The map $r \colon V \to C(X) , v \mapsto r(v)$, where $r(v)\colon X \to \R$
		is defined by $$r(v)(x)= \langle v, \alpha(x)\rangle $$ is a linear $S$-operator
		(between right $S$-actions) with $||r|| \leq 1$.
		\item [(ii)]
		$r(v_0) \in \RUC(X)$ for every norm continuous
		vector $v_0$ in $V$. Hence, if $h$ is strongly continuous
		then $r(V) \subset \RUC(X)$.
		\item [(iii)]
		$r(v_0) \in \mathrm{WRUC}(X)$ for every weakly  continuous
		vector $v_0$ in $V$. Hence, if $h$ is weakly continuous
		then $r(V) \subset \mathrm{WRUC}(X)$.

		\item [(iv)] If $V$ is reflexive, then $r(V) \subset \WAP(X)$.
	\end{itemize}
\end{lem}
\begin{proof}
(i) Weak-star continuity of $\a$ gives $r(v)\in C(X)$, and
$\|\a(x)\|\leq 1$ gives $\|r\|\leq 1$. By equivariance,
$r(v)s=r(vs)$.

(ii) and (iii) Apply the bounded linear operator $r$ to the orbit
map $s\mapsto v_0s$, using norm and weak continuity, respectively.

	(iv) If $V$ is reflexive, the orbit $vS$ is relatively weakly
	compact for each $v \in V$.
	By the (weak) continuity of the $S$-operator $r$, the same
	is true for the orbit of $r(v)$ in $C(X)$. %
\end{proof}

Conversely, every RUC (respectively, WRUC) function admits such a
realization, as the next proposition shows. For the reflexive case
see Theorem~\ref{t:mywap} below.

\begin{prop} \label{p-Telgen}
Let $X$ be an $S$-space with a separately continuous action and
$f\in C(X)$. The following conditions are equivalent
(cf.~\cite[Proposition~3.7]{Me-FRepres03} for the RUC case).
\begin{enumerate}
\item $f\in\RUC(X)$ (respectively, $f\in\mathrm{WRUC}(X)$).
\item There exist a Banach space $V$, a strongly (respectively,
weakly) continuous co-homomorphism $h\colon S\to\Theta(V)$,
a weak-star continuous equivariant map $\a\colon X\to B_{V^*}$
and $v\in V$ such that $f(x)=\langle v,\a(x)\rangle$ for every $x\in X$.
	\end{enumerate}
\end{prop}
\begin{proof}
(1) $\Rightarrow$ (2). Take
$V=\overline{\operatorname{span}}(\{f\}\cup fS)\subseteq C(X)$,
$v=f$ and $\a(x)=\delta_x|_V$. By Exercise~\ref{exe:WRUC} the
regular co-homomorphism on $V$ has the required continuity.
Here the weak topology of $V$ is induced by that of $C(X)$ by
the Hahn--Banach theorem.

(2) $\Rightarrow$ (1). Apply Lemma~\ref{comesEb}(ii),(iii).
\end{proof}

\begin{thm} \label{Tel2}
For every semitopological monoid $S$ and $f\in C(S)$ the following
conditions are equivalent (see \cite[Proposition~3.8]{Me-FRepres03}
for the RUC case).
	\begin{enumerate}
		\item
		$f \in \RUC(S)$ ($f \in \mathrm{WRUC}(S)$).
		\item $f$ is a matrix coefficient of a strongly (resp., weakly) continuous co-homomorphism
		$h\colon S \to \Theta(V)$ for a Banach space $V$.

	\end{enumerate}

If $S=G$ is a group then $h(G)\subseteq\Is(V)$.
\end{thm}
\begin{proof}
(1) $\Rightarrow$ (2). Apply Proposition~\ref{p-Telgen} to $X=S$.
For $\psi=\a(e)$ equivariance gives $f(s)=\langle vs,\psi\rangle$.

(2) $\Rightarrow$ (1). Apply Lemma~\ref{introversion}(3) to
$m_{v,\psi}s=L_\psi(vs)$. For a group, $h(g)$ and $h(g^{-1})$ are
mutually inverse contractions.
\end{proof}

\begin{remark}  \label{r:mat} \
	\begin{enumerate}
		\item
	The usage of
	``co-representations" of $G$ seems to be principal, in general.
Indeed, if $h\colon G\to\Is(V)$ is a homomorphism then the matrix
	coefficient $m_{v,\psi}$ is defined by
	$$
	m_{v, \psi}: G \to \R, \hskip 0.3cm g \mapsto \langle gv,
	\psi\rangle  =\langle v, \psi g\rangle  $$
	where $gv:=h(g)(v)$.
	If $h$ is strongly continuous then as in
	Lemma \ref{introversion} we get that $f=m_{v, \psi}$ necessarily is
	left uniformly continuous. It follows that if $f \in \RUC(G)$ but
	$f \notin \LUC(G)$ then $f$ cannot be represented as a matrix
	coefficient of a \emph{strongly continuous} representation on a
	Banach space. However, it is possible for co-homomorphisms (Theorem \ref{Tel2}).
	\item
	If $V$ is reflexive then the situation is symmetric.
	The reflexivity of $V$ implies by Theorem
	\ref{t:dual} that the dual representation (co-representation) of a
	given continuous co-representation (resp., representation) is also
	continuous.
	Turning to the dual (reflexive) representation we can rewrite every matrix coefficient of a co-representation as a matrix coefficient defined by means of
	the dual representation.  Similarly, matrix coefficients of a representation on
	a reflexive space can be treated as a matrix coefficient of a
	co-representation.
	\item If $V$ is reflexive and $S=G$ is a group then in Definition
	\ref{d:repr} weakly continuous homomorphism $h: G \to \Theta(V)$
	is necessarily strongly continuous (Corollary~\ref{c:w=s}).
	\een
\end{remark}

\nt\textbf{Example.}\enspace
\phantomsection\label{ex:WAP-not-RUC}
Even for the left regular action of a topological monoid $S$ we
may have $\WAP(S)\not\subseteq\RUC(S)$. Let $H=\ell_2$ and let
$S=\Theta(H)_s$ be the monoid of contractions with the strong
operator topology. Multiplication is jointly continuous since the
operators are contractions. The co-homomorphism $h(T)=T^*$ is
weakly continuous. Identifying $H$ with its dual, we get
\[
 f(T):=\langle Te_1,e_1\rangle=\langle T^*e_1,e_1\rangle
       \quad\text{and hence}\quad f\in\WAP(S)
\]
by Lemma~\ref{introversion}(4). Put
$A_nx=\langle x,e_n\rangle e_1$ and
$B_nx=\langle x,e_1\rangle e_n$. Then $A_n\to 0$ strongly, whereas
\[
 \|fA_n-f0\|_\infty\geq |f(A_nB_n)-f(0)|=1.
\]
Thus $f\notin\RUC(S)$. By Theorem~\ref{Tel2}, $f$ cannot be a
coefficient of any strongly continuous contractive co-representation.
Here $T\mapsto T$ is itself a strongly continuous homomorphism,
in agreement with Remark~\ref{r:mat}(1).

\sk
\begin{defin} \label{d:coming1}
In this discussion of functions we allow $S$-compactifications
with separately continuous actions on both spaces. We specify joint
continuity of the action on the compact target when required
(cf.~Definition~\ref{d:comp}).
	\ben
\item We say that $f\in C(X)$ \emph{comes from} an $S$-compactification
$\nu\colon X\to Y$ if $f=f'\circ\nu$ for some $f'\in C(Y)$.
	\begin{equation*}
		\xymatrix { X \ar[dr]_{f} \ar[r]^{\nu} & Y
			\ar[d]^{f'} \\
			& \R }
	\end{equation*}

\item A function $f\in C(S)$ \emph{comes from} a pointed compact
system $(Y,y_0)$ if $f(s)=F(sy_0)$ for some $F\in C(Y)$ and all $s\in S$.
Taking $\nu(s)=sy_0$ and replacing $Y$ by $\overline{Sy_0}$ gives
a compactification as in (1).
\item The algebra $\mathrm{RMC}(X)$ consists of the functions coming
from separately continuous compactifications of $X$. Those coming
from compactifications with jointly continuous action on the target
form $\RUC(X)$ (Theorem~\ref{p:RUC-comp}).
\item For a class $\Gamma$ of compact $S$-systems, $\Gamma(X)$
denotes the set of all functions on $X$ coming from
$S$-compactifications $\nu\colon X\to Y$ with $(S,Y)\in\Gamma$.
\item In particular, $\Gamma(S)$ refers to the left regular action
of $S$ on itself.
\item If all systems in $\Gamma$ have jointly continuous actions,
then $\Gamma(X)\subseteq\RUC(X)$.
	\een
\end{defin}

For the description by subalgebras of $\mathrm{RMC}(X)$ see
\cite[Definition~3.13 and Proposition~3.15]{Me-cs07}, where the
notation is $\mathrm{LMC}$. See also Exercise~\ref{r:actions}
and \cite{Me-FRepres03}.

A word of caution
about our notation $\mathrm{WRUC}(S), \mathrm{RUC}(S), \mathrm{RMC}(S)$. Note that in \cite{BJMo} the corresponding notation
is $\mathrm{WLUC}(S)$, $\mathrm{LUC}(S)$, $\mathrm{LMC}(S)$ (and sometimes $\mathrm{WLC}(S)$, $\mathrm{LC}(S)$, \cite{BJM}).

\sk

Recall that by Theorem \ref{t:C=R} an $S$-space $X$ %
is strongly representable on some Banach space $V$
if and only if $X$ is $S$-Tychonoff.

\begin{remark} \label{r:gelfand-algebra}
		Let $\Acal$ be a closed unital subalgebra of $C(X)$ for some
	topological space $X$.  We let $\nu_{\Acal}\colon  X \to X^{\Acal}$ be the
	associated compactification map, where, as before, $X^{\Acal}$ is
	the corresponding Gelfand space (maximal ideal space) of $\Acal$. For instance, the
	\emph{greatest ambit}
	(see, for example, \cite[\S2]{Usp-comp} and \cite{Vr-bookDS93})
	of a topological group $G$ is the compact $G$-space
	$G^{\mathrm{RUC}}:=G^{\mathrm{RUC}(G)}$. It defines the
	\emph{universal %
		dynamical semigroup compactification} of $G$.

	For
	$\Acal=\mathrm{WAP}(G)$ we get the \emph{universal semitopological
		compactification} $G \to G^{\mathrm{WAP}}$ of $G$, which is the
	universal WAP compactification of $G$ (see \cite[Theorems~5.3 and~5.5]{LG1}).
\end{remark}

For every semitopological semigroup $S$ the maximal right
topological semigroup compactification corresponds to
$\mathrm{RMC}(S)$. Requiring joint continuity of the action on
the compact target gives the algebra $\RUC(S)$.
	If in the definition of a semigroup
	compactification $(\g,T)$ we remove the %
	condition
	$\gamma(S) \subset \Lambda(T)$ then maximal compactifications %
	need not exist (See \cite[Example V.1.11]{BJMo}
	which is due to J. Baker).

	\begin{remark} \label{r:ex} \
		\ben
		\item Recall that $\mathrm{RUC}(G)$ generates the topology of $G$ for
		every topological group $G$. It follows that the corresponding
		canonical representation
		({\it Teleman's representation})
		$$(h,\a_{\mathrm{RUC}})\colon  (G,G) \rightrightarrows (\Theta(V)^{op},
B^*)$$ on $V:=\RUC(G)$ is proper. The co-homomorphism $h$
gives the topological group embedding $g\mapsto h(g^{-1})$ of
$G$ into $\Is(V)_s$ (see \cite[Theorem~2.4.1]{Pe-where99}).
\item By \cite[Theorem~4.5]{MPU01}, the natural projection
$q\colon G^{\RUC}\to G^{\WAP}$ is a homeomorphism iff $G$ is
precompact, equivalently iff $\RUC(G)=\WAP(G)$.
E.~Glasner \cite[Theorem~8]{Glasner-new} proved that $G$ is
precompact iff $\RUC(G)=\Tame(G)$. Here $\Tame(G)$ refers to
jointly continuous compact tame systems.
\item For the nontrivial Polish group $G=H_+[0,1]$, the universal
semitopological compactification $G^{\WAP}$ is trivial, i.e.,
every WAP function on $G$ is constant
\cite[Main Theorem~3.1]{Me-Rup01}. Equivalently, every weakly
continuous representation $G\to\Is(V)$ on a reflexive space is trivial.
		\item
For the same group every SUC function is constant. In particular,
every Asplund function is constant and every strongly continuous
representation on an Asplund space is trivial
\cite[Theorems~8.3 and~10.3]{GM-NewAlg08}
(see Theorems~\ref{interval} and~\ref{t:conclusions} below).
Every metrizable right topological semigroup compactification
of $H_+[0,1]$ is trivial \cite[Theorem~10.6]{GM-NewAlg08}.
The group is Rosenthal representable
\cite[Theorem~7.8]{GM-AffComp13} (see Theorem~\ref{H_+}).

		\een
	\end{remark}

\begin{remark} \label{r:univ} \
\begin{enumerate}
\item Let $\Pcal$ be a class of compact separately continuous
$S$-systems containing the one-point system and closed under products,
closed subsystems and $S$-isomorphisms. Following
\cite[Ch.~IV]{Vr-bookDS93}, we call such a class \emph{suppable}.
Denote by $\Pcal_c$ its subclass of jointly continuous systems.

There exists a universal $S$-compactification
$u_{\Pcal}\colon X\to X^{\Pcal}$ with $(S,X^{\Pcal})\in\Pcal$ and
$u_{\Pcal}^*C(X^{\Pcal})=\Pcal(X)$. Indeed, for each $f\in\Pcal(X)$
choose a compactification witnessing this and take the closure of
the image of the diagonal map into their product. The resulting
system belongs to $\Pcal$ and every $f\in\Pcal(X)$ extends over it.
Conversely, every continuous function on this system pulls back to
a member of $\Pcal(X)$. This proves the equality and identifies
$X^{\Pcal}$ with the Gelfand space of the closed unital $S$-invariant
subalgebra $\Pcal(X)$. Every other compactification in $\Pcal$
factors through $u_{\Pcal}$ since its continuous functions separate
points. The same construction applies to $\Pcal_c$.
See \cite[Remark~1.19]{GM-AffComp13} for monoids and
\cite[Proposition~2.9]{GM-hns06} for continuous group actions.

\item For $X=S$ the algebra $\Pcal(S)$ is m-introverted.
Indeed, for $p\in S^{\Pcal}$ and $F\in C(S^{\Pcal})$ the function
$s\mapsto F(sp)$ comes from the subsystem $\overline{Sp}$ and
thus belongs to $\Pcal(S)$. These are precisely the coefficients
obtained by evaluation at the multiplicative means
(Definition~\ref{def-day}). By Fact~\ref{f:adm}(1) we obtain the
universal semigroup compactification $S\to P:=S^{\Pcal}$.
For a monoid, $P\cong E(S,P)$. For an arbitrary semigroup,
$P\cong E(S,P^1)$ by Lemma~\ref{l:Env-all}(4).
See also \cite[Theorem~3.3.4]{BJM}.

\item We are especially interested in WAP, HNS and tame systems
(Definitions~\ref{d:WAP} and~\ref{d:HNS+tame}), and in the subclass
of WAP systems admitting sufficiently many weakly continuous Hilbert
representations. The following table gives our notation.
\index{function!tame}\index{function!Asplund}
\[
\begin{array}{c|ccc}
 \text{Action on the compact target} & \mathrm{WAP} & \mathrm{HNS} & \text{tame}\\ \hline
 \text{separately continuous} & \WAP(X) & \Asp_{s.c}(X) & \Tame_{s.c}(X)\\
 \text{jointly continuous} & \WAP(X)\cap\RUC(X) & \Asp(X) & \Tame(X)
\end{array}
\]
In the separately continuous case these systems admit sufficiently
many weakly continuous representations on reflexive, Asplund and
Rosenthal spaces, respectively. For jointly continuous actions one
can take strongly continuous representations (Theorem~\ref{t:Bomba}).
	\end{enumerate}

\end{remark}

\begin{lem} \label{l:classes} (cf.~\cite[Lemma~1.20]{GM-AffComp13})
	\begin{enumerate}
		\item For every $S$-space $X$ we have
		$\mathrm{RUC}(X) \subset \mathrm{WRUC}(X) \subset \mathrm{RMC}(X)  \subset C(X)$.
If $\Pcal$ as in Remark~\ref{r:univ} is also preserved by factors,
then $f\in\Pcal(X)$ iff the cyclic system $X_f$ belongs to $\Pcal$.
Moreover,
\[
             \Pcal_c(X)=\Pcal(X)\cap\RUC(X).
\]
		\item If $X$ is a compact $S$-system with continuous action
		then %
	$\mathrm{RUC}(X)=\mathrm{WRUC}(X)$ $=\mathrm{RMC}(X)$ $=C(X)$.
		\item
		If $S=G$ is a {\accent20 C}ech-complete semitopological group then for every separately continuous action of $G$ on $X$ we have
		$\mathrm{RUC}(X)=\mathrm{WRUC}(X)=\mathrm{RMC}(X)$;
		in particular, $\mathrm{RUC}(G)=\mathrm{WRUC}(G)=\mathrm{RMC}(G)$.
		\item %
If $S$ is a $k$-space then $\mathrm{WRUC}(X)=\mathrm{RMC}(X)$
for every $S$-space $X$.

	\end{enumerate}
\end{lem}
\begin{proof}
(1) Norm continuity implies weak continuity. For the inclusion
$\mathrm{WRUC}(X)\subseteq\mathrm{RMC}(X)$ use Exercise~\ref{r:actions}(1)
with $V=\mathrm{WRUC}(X)$ and evaluation at $f\in V$.
For $f\in C(X)$ put $I=[-\|f\|,\|f\|]$ and
\[
 \pi_f(x)(t)=f(tx)\quad(t\in S^1),\qquad
 X_f=\operatorname{cl}_p\pi_f(X)\subseteq I^{S^1}.
\]
Here $(s\omega)(t)=\omega(ts)$, so $\pi_f$ is equivariant.
If $f=F\circ\nu$ with $\nu\colon X\to Y$ a compactification in
$\Pcal$, the map $y\mapsto(F(ty))_{t\in S^1}$ is a continuous
onto $S$-map from $Y$ to $X_f$. Thus $X_f\in\Pcal$.
Conversely, evaluation $\widehat e$ at the identity gives
$f=\widehat e\circ\pi_f$.

If also $f\in\RUC(X)$, the unital closed algebra generated by
$fS^1$ is contained in $\RUC(X)$. It is precisely the pullback of
$C(X_f)$ since the coordinates separate points. By
Theorem~\ref{p:RUC-comp} the action on $X_f$ is jointly continuous.
This proves the nontrivial inclusion in the equality.

(2) Apply Lemma~\ref{f-c=r} and (1).

(3) Apply Remark~\ref{r:comp}(1) to the compact target.

(4) Let $f=F\circ\nu\in\mathrm{RMC}(X)$, with $\nu\colon X\to Y$
a separately continuous compactification. On each compact subset
$K\subseteq S$ the map $s\mapsto Fs$ into $C(Y)$ is pointwise
continuous. Its image is norm bounded and pointwise compact, hence
weakly compact by Fact~\ref{f:GrothDLP}(2). The weak and pointwise
topologies coincide on this image. Thus the orbit map is weakly
continuous on every $K$ and hence on $S$, since $S$ is a $k$-space.
Applying the bounded linear pullback $\nu^*$ gives
$f\in\mathrm{WRUC}(X)$. See also \cite[p.~173]{BJM}.
\end{proof}

\begin{remark} \label{r:Milnes-Pym}
For the additive group $\Q$ with its usual topology the example of
Milnes and Pym \cite[p.~207]{MilnesPym76} gives
$\RUC(\Q)\ne\mathrm{RMC}(\Q)$ (see also \cite[p.~174]{BJM}).
Since $\Q$ is metrizable, Lemma~\ref{l:classes}(4) yields
\[
 \RUC(\Q)\subsetneq\mathrm{WRUC}(\Q)=\mathrm{RMC}(\Q).
\]
\end{remark}

\begin{defin} \label{d:admS} \cite[Definition~1.21]{GM-AffComp13}
	Let $X$ be a compact $S$-space with a separately continuous action $\pi\colon S \times X \to X$.
	We say that $X$ is WRUC-\emph{compatible}
	(or that $X$ is WRUC) if $C(X)=\textrm{WRUC}(X)$.
	An equivalent condition is that
	the induced action $\pi_P\colon S \times P(X) \to P(X)$ be separately continuous (Lemma \ref{cont-act}).
\end{defin}

\begin{remark} \label{r:WRUC}
Each of the following conditions implies WRUC-compatibility
\cite[Remark~1.22 and Proposition~7.5]{GM-AffComp13}.
\begin{itemize}
\item[(a)] The action $S\times X\to X$ is jointly continuous.
\item[(b)] $S$ is a $k$-space (e.g., metrizable).
\item[(c)] $(S,X)$ is WAP.
\item[(d)] $(S,X)$ is tame.
\end{itemize}
Indeed, (a) and (b) follow from Lemma~\ref{l:classes}, since
$C(X)=\mathrm{RMC}(X)$ for compact $X$. For (c) and (d) use
$\WAP(X)\subseteq\mathrm{WRUC}(X)$ and
$\Tame_{s.c}(X)\subseteq\mathrm{WRUC}(X)$
(Proposition~\ref{p:tame-is-wruc2}).
\end{remark}

\begin{defin} \label{d:coming2} (cf.~\cite[\S3]{Me-Hilb08})
	\ben
	\item
	Denote by $\Hilb(X)$ the set of all continuous functions on a
	$G$-space $X$ which come from Hilbert representable
	$G$-compactifications $\nu\colon  X \to Y$. In particular, for the
	canonical left $G$-space $X:=G$ we get the definition of
	$\Hilb(G)$. Similarly one can define the sets $\Hilb_{app}(X)$ and
	$\Hilb_{app}(G)$.
	\item Replacing in the previous definition ``Hilbert" by ``reflexive"
	we get the definitions of the sets $Ref(X)$ and $Ref_{app}(X)$.
\een
\end{defin}

In fact, $\Hilb_{app}(X)=\Hilb(X)$ and $Ref_{app}(X)=Ref(X)$.
Apply Lemma~\ref{l:subclass} below and the countable $l_2$-sum
construction of Lemma~\ref{l:sum}. For a countable product one
first scales the representing maps into the dual unit balls and
then weights the $n$-th map by $2^{-n}$.
See \cite[Lemmas~3.2--3.3 and Proposition~3.5]{Me-Hilb08}.
At the same time $\Hilb_{app} \neq \Hilb$ and $Ref_{app} \neq Ref$ even for the trivial group
(just take a compact space which is not an Eberlein compactum).

\begin{lem} \label{l:subclass} (cf.~\cite[Lemma~3.2]{Me-Hilb08})
Let $\Gamma_0\subseteq\Gamma$ be classes of compact $S$-spaces
closed under $S$-isomorphisms. Assume that
\bit
\item[(a)] every member of $\Gamma$ is a closed subsystem of a
product of members of $\Gamma_0$,
\item[(b)] $\Gamma_0$ is closed under closed subsystems and
countable products.
\eit
Then $\Gamma(X)=\Gamma_0(X)$ for every $S$-space $X$.
\end{lem}
\begin{proof}
Let $f=F\circ\nu$, where $\nu\colon X\to Y$ is a compactification,
$Y\in\Gamma$ and $F\in C(Y)$. By (a) identify $Y$ with a closed
subsystem of $\prod_{i\in I}Y_i$, where $Y_i\in\Gamma_0$.
The functions on $Y$ depending on finitely many coordinates form
a unital subalgebra separating points. By the Stone--Weierstrass
theorem there is a sequence of such functions converging uniformly
to $F$. Let $J$ be the countable union of their finite sets of
coordinates. Then for $y,z\in Y$,
\[
 \operatorname{pr}_J(y)=\operatorname{pr}_J(z)
       \quad\Longrightarrow\quad F(y)=F(z).
\]
The projection $q\colon Y\to Y_J:=\operatorname{pr}_J(Y)$ is a
quotient map, so $F=F'\circ q$ for some $F'\in C(Y_J)$.
By (b), $Y_J\in\Gamma_0$. Thus $f=F'\circ q\circ\nu$ belongs to
$\Gamma_0(X)$. The reverse inclusion is immediate.
\end{proof}

\sk
\section{Operator compactifications}
\label{s:OCandW}

We follow \cite[\S2]{GM-AffComp13}, with a qualification concerning
Proposition~2.5 of the arXiv version (see Proposition~\ref{p:factorOC}).
Throughout this section $S$ is a semitopological semigroup.
For operator compactifications we allow weakly continuous
co-representations. For a Banach space $V$ and such a co-representation
$h\colon S\to\Theta(V)$, the dual action on the weak$^*$ compact
ball $B^*=B_{V^*}$ is separately continuous
(Exercise~\ref{exe:w-cont}). If $h$ is strongly continuous, this action
is jointly continuous by Lemma~\ref{l:opp}.

For a weakly almost periodic semigroup of operators on a Banach space
the weak operator closure is a compact semitopological semigroup
\cite[Theorem~3.1]{LG1}. In general we obtain right topological semigroup
compactifications. See Witz \cite{Wi} and Junghenn \cite[\S3]{Ju}.
For the use of operators in topological dynamics see also
R.~Ellis \cite{Ellis69}.

We describe the construction for locally convex spaces, using adjoints
to obtain the right topological version. Let $h\colon S\to L(V)$ be a
weakly continuous co-homomorphism on a locally convex space $V$ such
that $h(S)$ is an equicontinuous family of continuous linear operators.
As in \cite[\S3]{Ju}, we take the strong dual $V^*_\beta$ and endow
$V^{**}=(V^*_\beta)^*$ with the topology of uniform convergence on
equicontinuous subsets of $V^*$. Write $i\colon V\to V^{**}$ for the
canonical map.

On $L(V^*_\beta)$ we use the weak$^*$ operator topology, i.e., the
topology of pointwise weak$^*$ convergence. Put
\[
 j_h\colon S\to P:=\overline{h(S)^{op}}\subseteq L(V^*_\beta),
 \qquad j_h(s)=h(s)^*,
\]
where $h(S)^{op}$ is identified with the semigroup of adjoints.
Then $j_h$ is a continuous homomorphism, since $h(st)=h(t)h(s)$ and
all the matrix coefficients are continuous.
Indeed, the coordinates defining this topology are
\[
 \widetilde m(v,\psi)(p)=\langle v,p\psi\rangle=(vp)(\psi),
 \qquad vp:=p^*i(v)\in V^{**}\quad (v\in V,\ \psi\in V^*).
\]
For each $\psi\in V^*$ the set $\{h(s)^*\psi:s\in S\}$ is
equicontinuous, hence relatively weak$^*$ compact by the
Alaoglu--Bourbaki theorem. By Tychonoff's theorem the closure of
$j_h(S)$ in $(V^*,w^*)^{V^*}$ is compact. Every pointwise limit $p$ in this
closure is linear and belongs to $L(V^*_\beta)$. Indeed, for every
bounded $D\subset V$ we have
\[
 \sup_{v\in D}|(p\psi)(v)|
 \leq \sup_{w\in h(S)D}|\psi(w)|,
\]
and $h(S)D$ is bounded by equicontinuity. Thus this closure is $P$.

Right translations on $L(V^*_\beta)$ are continuous, and left
translation by each $h(s)^*$ is continuous since $h(s)^*$ is
weak$^*$ continuous. By Remark~\ref{r:closureRTS}, $P$ is a compact
right topological semigroup and $j_h(S)\subseteq\Lambda(P)$.
Following Junghenn, we call $j_h$ the \emph{operator compactification}
of $S$ induced by $h$.

Equivalently, $p\mapsto(v\mapsto vp)$ identifies $P$ with the
pointwise weak$^*$ closure of $\{i\circ h(s):s\in S\}$ in $L(V,V^{**})$.
Indeed, for each equicontinuous $F\subset V^*$ the set $pF$ is
equicontinuous, being contained in the weak$^*$ closure of
$\bigcup_{s\in S}h(s)^*F$. Thus $v\mapsto vp$ is continuous, and
the coordinates in the two descriptions coincide.

The matrix coefficients of $h$ form the family
\[
 m(V,V^*)=\{m(v,\psi):v\in V,\ \psi\in V^*\},
 \qquad m(v,\psi)(s)=\langle h(s)v,\psi\rangle.
\]
They belong to $C(S)$ by weak continuity of $h$ and boundedness of
each orbit $h(S)v$.
The \emph{coefficient algebra} $A_h$ is the closed unital subalgebra
of $C(S)$ generated by $m(V,V^*)$. The \emph{coefficient space} $M_h$
is the closed linear span of the coefficients and the constants. Thus
\[
 A_h=\lan m(V,V^*)\ran,\qquad
 M_h=\overline{sp}^{norm}(m(V,V^*)\cup\{\mathbf{1}\}).
\]

\begin{lem} \label{l:by-coef-alg}
	Let $j_h\colon S\to P$ be the operator compactification induced by
	a weakly continuous equicontinuous co-representation
	$h\colon S\to L(V)$ on a locally convex space $V$.
	Then $j_h^*C(P)=A_h$.
\end{lem}

\begin{proof}
	Each $m(v,\psi)$ is the pullback under $j_h$ of the continuous
	function $p\mapsto\langle v,p\psi\rangle=(vp)(\psi)$ on $P$.
	These functions separate the points of $P$. Now apply the
	Stone--Weierstrass theorem.
\end{proof}

\begin{fact} \label{f:functionals} \emph{(Banach-Grothendieck theorem)}
	\cite[Cor.~2.6]{AsEl} (see also \cite[Fact~1.13]{GM-AffComp13}).
	If $V$ is a Banach space then for every continuous linear functional
	$u\colon V^* \to \R$ on the dual space $V^*$ the following are equivalent:
	\ben
	\item $u$ is $w^*$-continuous.
	\item The restriction $u|_{B^*}$ is $w^*$-continuous.
	\item $u$ is the evaluation at some point of $V$. That is, $u \in i(V)$,
	where $i\colon  V \hookrightarrow V^{**}$ is the canonical embedding.
	\een
\end{fact}
\begin{proof}
Only (2) $\Rightarrow$ (3) needs proof. Given $\eps>0$, continuity
at $0$ on $B^*$ gives a finite-dimensional subspace $F\subseteq V$
such that $\|u|_{F^\perp}\|\leq\eps$. By the Hahn--Banach theorem
extend $u|_{F^\perp}$ to $w\in V^{**}$ with $\|w\|\leq\eps$.
Then $u-w\in(F^\perp)^\perp=i(F)$. Since $i(V)$ is norm closed,
$u\in i(V)$.
\end{proof}

\sk
{\bf The enveloping semigroup of a Banach space}
\sk
\label{s:WS}

To every Banach space $V$ we associate a compact right topological
affine semigroup $\E(V)$. For reflexive $V$ it is just $\Theta(V)^{op}$
with the weak operator topology (Lemma~\ref{l:refl}). We will see that
$\E(V)$ is metrizable iff $V$ is separable Asplund
(Theorem~\ref{t:metr-W}). For separable $V$, $\E(V)$ is a Rosenthal
compactum iff $V$ is a Rosenthal space (Theorem~\ref{t:W=Ros-c}).

Let $\Theta(V)$ be the semigroup of all non-expanding linear operators
on $V$. Unless otherwise stated, we give $\Theta(V)$ the weak operator
topology. As in Section~\ref{s:sbsOnBan}, the action of $\Theta(V)^{op}$
on $B^*$ given by $(T^{op},\psi)\mapsto T^*\psi$ is separately continuous.

\begin{defin} \label{d:envBan}
	Given a Banach space $V$ we denote by $\E(V)$ the enveloping semigroup of the dynamical system $(\Theta(V)^{op}, B^*)$.
	We say that $\E(V)$ is the \emph{enveloping semigroup of $V$}. %
\end{defin}

The Ellis compactification
\[
 j\colon\Theta(V)^{op}\to\E(V),\qquad j(T^{op})=T^*|_{B^*},
\]
is a topological embedding, since the coordinates
$\langle v,T^*\psi\rangle=\langle Tv,\psi\rangle$ for $v\in V$,
$\psi\in B^*$ determine the weak operator topology.
We identify $\Theta(V)^{op}$ with its image. By Lemma~\ref{l:W=E}(2),
$\E(V)$ can also be identified with the weak$^*$ operator closure
of the adjoint monoid in $L(V^*)$. It is a compact admissible right
topological semigroup. It is affine since the adjoint monoid is convex
and composition is affine in each variable.
If $V$ is separable, then $B^*$ is metrizable, so $\E(V)$ is separable
by Lemma~\ref{l:Env-all}(5).

\begin{defin} \label{d:standard-operator}
Let $h\colon S\to\Theta(V)$ be a weakly continuous co-homomorphism
on a Banach space $V$. We call
\[
 j_h\colon S\to\overline{h(S)^{op}}\subseteq\E(V),
 \qquad s\mapsto h(s)^*|_{B^*},
\]
the \emph{standard operator compactification} of $S$ generated by $h$.
Here the closure is taken in $\E(V)$.
\end{defin}

\begin{defin} \label{d:reprCRTS}
	Let $\a\colon P \to K$ be a continuous (not necessarily onto) homomorphism
	between compact right topological admissible semigroups.
	Let $S\subseteq\Lambda(P)$ be a subsemigroup dense in $P$.
	\ben
	\item
	$\a$ is $S$-\emph{admissible} if $\a(S) \subset \Lambda(K)$.
	\item
	$\a$ is \emph{admissible} if it is $S$-admissible with respect to
	some dense subsemigroup $S \subset \Lambda(P)$.
	\item
	$P$ is \emph{representable} on a Banach space $V$ if there exists an admissible embedding $\a$ of $P$ into $\E(V)$.
	If $V$ is Rosenthal (Asplund, reflexive) then we say that $P$ is Rosenthal (Asplund, reflexively) representable.
	\een
\end{defin}

For every standard operator compactification $j_h$ the inclusion
$\overline{j_h(S)}\hookrightarrow\E(V)$ is $j_h(S)$-admissible,
since $j_h(S)\subseteq\Theta(V)^{op}\subseteq\Lambda(\E(V))$.
In fact, $\Theta(V)^{op}=\Lambda(\E(V))$ by Lemma~\ref{l:transit}(5).

\begin{lem} \label{l:W=E}
	\ben
	\item The standard operator compactification $j_h$ generated by a
	weakly continuous co-homomorphism $h\colon S\to\Theta(V)$ is
	equivalent to the Ellis compactification
	$j\colon S\to E(S,B^*)$ of the dual action. Their algebra is
	$A_h=\lan m(V,V^*)\ran$.
	\item The weak$^*$ operator closure of $\{T^*:T\in\Theta(V)\}$ in
	$L(V^*)$ is naturally isomorphic to $\E(V)$. The algebra of the
	compactification $\Theta(V)^{op}\hookrightarrow\E(V)$ is $A_{h_0}$,
	where $h_0\colon\Theta(V)^{op}\to\Theta(V)$ is the canonical
	co-homomorphism $h_0(T^{op})=T$.
	\item The natural inclusion $\a\colon E(S,B^*)\hookrightarrow\E(V)$
	is $j(S)$-admissible.
	\een
\end{lem}
\begin{proof}
(1) Every operator in the weak$^*$ operator closure $P$ of
$\{h(s)^*:s\in S\}$ is a linear contraction. Restriction to $B^*$
is a continuous homomorphism from $P$ onto $E(S,B^*)$ by compactness
and density. It is injective by linearity, hence a homeomorphism.
It sends $h(s)^*$ to $j(s)$. Now apply Lemma~\ref{l:by-coef-alg}.

(2) Apply (1) to $S=\Theta(V)^{op}$ and $h=h_0$.

(3) We have $\a(j(S))=j_h(S)\subseteq\Theta(V)^{op}\subseteq
\Lambda(\E(V))$.
\end{proof}

\begin{prop} \label{p:factorOC}
	Let $\g\colon S\to P$ be a right topological semigroup compactification
	of a semitopological semigroup $S$. The following are equivalent.
	\ben
	\item $\g$ is a dynamical compactification (Definition~\ref{d:semcomp}(2)),
	i.e., the associated action $S\times P\to P$, $(s,p)\mapsto\g(s)p$,
	is jointly continuous.
	\item $\g$ is a factor of a standard operator compactification induced
	by a strongly continuous co-representation of $S$ on a Banach space.
	\een
\end{prop}
\begin{proof}
	(1) $\Rightarrow$ (2). The action on $P^1$ is jointly continuous
	since at an adjoined isolated identity $e$ we have $se=\g(s)$.
	By Lemma~\ref{f-c=r}, the regular co-representation on $V=C(P^1)$
	is strongly continuous. The evaluation embedding $x\mapsto\delta_x$ identifies
	$P^1$ with a closed $S$-subspace of $B^*$. By Lemma~\ref{l:Env-all}(3)
	and~\ref{l:Env-all}(4) we have a continuous onto homomorphism
	$E(S,B^*)\to E(S,P^1)\cong P$ taking $j(s)$ to $\g(s)$.
	Now apply Lemma~\ref{l:W=E}(1).

	(2) $\Rightarrow$ (1). Let $h$ be the co-representation in (2).
	By Lemma~\ref{l:W=E}(1) and Fact~\ref{GRS}, $\g^*C(P)\subseteq A_h$.
	Every coefficient of $h$ belongs to $\RUC(S)$ by Lemma~\ref{introversion}(3).
	Hence $A_h\subseteq\RUC(S)$ and (1) follows from Theorem~\ref{p:RUC-comp}.
\end{proof}

\nt\textbf{Remark.}\enspace
If $(S,P)$ is WRUC-compatible (in particular, if $S$ is a $k$-space,
see Remark~\ref{r:WRUC}), the proof of (1) $\Rightarrow$ (2) gives (2)
with a weakly continuous co-representation. Indeed, the regular
co-representation on $C(P)$ is weakly continuous by Exercise~\ref{exe:WRUC},
and adjoining an isolated identity adds only the continuous coordinate
$s\mapsto f(\g(s))$ for $f\in C(P^1)$.
Separate continuity on $P$ alone does not suffice even for this weaker
conclusion, as the counterexample below shows.

\sk
\nt\textbf{Characterization.}\enspace
$\g$ is a factor of an operator compactification iff
$\g^*C(P)\subseteq\langle\mathrm{WRUC}(S)\rangle$.
Indeed, the coefficients of every weakly continuous equicontinuous
representation belong to $\mathrm{WRUC}(S)$
(Lemma~\ref{introversion}(3), whose proof applies also in the locally convex
case by equicontinuity). Apply Lemma~\ref{l:by-coef-alg} and Fact~\ref{GRS}.
Conversely, the regular representation on $\mathrm{WRUC}(S^1)$ restricted
to $S$ is weakly continuous and has coefficient algebra
$\langle\mathrm{WRUC}(S)\rangle$. Indeed, evaluation at the identity gives
every $f\in\mathrm{WRUC}(S)$ as a coefficient (extend $f$ arbitrarily
at an adjoined isolated identity).

\sk
\begin{samepage}
\nt\textbf{Counterexample.}\enspace
Let $F=\Z/2\Z$, $K=F^{\N}$ and give $D=F^{(\N)}$ the discrete topology.
The maps $T_{a,u}(x,i)=(x+a,i+u(x))$ of $X=K\times F$, with
$(a,u)\in D\times C_p(K,F)$, form a countable topological group $G$
in the product topology, acting separately continuously on $X$.
For the Ellis compactification $\g\colon G\to P=E(G,X)$ the function $f(T_{a,u})=u(0)$,
with values in $\{0,1\}\subset\R$, belongs to $\g^*C(P)$ by evaluation at $(0,0)$.

Let $m$ be a weak$^*$ cluster point of the uniform means on the increasing
finite subgroups $G_n$ where $a$ is supported on the first $n$ coordinates
and $u$ depends only on them. Since $G=\bigcup_n G_n$, $m$ is left invariant. For
$h\in\mathrm{WRUC}(G)$, as $s\to e$,
\[
 m((hs-h)^2)=2m(h^2)-2m(h\cdot hs)\longrightarrow 0.
\]
The functions satisfying this limit form a uniformly closed unital algebra.
But for $s=T_{0,\mathbf1_U}$ with $U\subset K$ clopen,
$(fs-f)^2(T_{a,u})=\mathbf1_U(a)$, so $m((fs-f)^2)$ equals the Haar
probability of $U$. This can exceed $1/2$ while $U$ misses any prescribed
finite subset of $K$. Hence $f\notin\langle\mathrm{WRUC}(G)\rangle$
and $\g$ is not a factor of any operator compactification.
\end{samepage}

\sk
Operator compactifications are not closed under factors.
Indeed, $\Z\to\beta\Z=\Z^{\RUC}$ is an operator
compactification (Remark~\ref{r:intro}(1)), and the distal compactification
$\Z\to\Z^{\mathrm{D}(\Z)}$ is a factor of it.
By Theorem~\ref{e:dist-not}, the latter is not an operator compactification
and the compact right topological group $\Z^{\mathrm{D}(\Z)}$ admits
no admissible embedding into $\E(V)$ for any Banach space $V$.
Later we will study which semigroup compactifications can be realized
as standard operator compactifications on Banach spaces of a given class.

\sk

When $V$ is understood we write $\E=\E(V)$, $\Theta=\Theta(V)$
and $\Theta^{op}=\Theta(V)^{op}$. Denote the closed unit balls of
$V$, $V^*$ and $V^{**}$ by $B$, $B^*$ and $B^{**}$, respectively,
and the unit sphere of $V$ by $S_V$.

\begin{lem} \label{l:transit} (cf.~\cite[Lemma~2.6]{GM-AffComp13})
	Let $V$ be a Banach space. In (1)--(4) take $v\in S_V$ and
	$\psi\in S_{V^*}$.
	\ben
	\item $\Theta v=B$.
	\item $v\E=B^{**}$.
	\item $\overline{\Theta^{op}\psi}^{\,\|\cdot\|}=B^*$.
	\item $\E\psi=B^*$.
	\item $\Lambda(\E)=\Theta^{op}$.
	\een
\end{lem}
\begin{proof}
(1) Choose $f\in S_{V^*}$ with $f(v)=1$. For every $z\in B$ the
operator $A(f,z)\colon x\mapsto f(x)z$ belongs to $\Theta$ and sends
$v$ to $z$.

(2) The map $\E\to (B^{**},w^*)$, $p\mapsto vp$, is continuous.
By (1) its image contains $i(B)$, which is weak$^*$ dense in $B^{**}$
by Goldstine's theorem. Now use compactness.

(3) We strengthen the weak$^*$ density in
\cite[Lemma~2.6(3)]{GM-AffComp13}. Choose $z_n\in B$ with
$\psi(z_n)\to1$. For every $\phi\in B^*$ we have $A(\phi,z_n)\in\Theta$
and
\[
 A(\phi,z_n)^*\psi=\psi(z_n)\phi\longrightarrow\phi
 \quad\text{in norm}.
\]

(4) The set $\E\psi$ is weak$^*$ compact and contains $\Theta^{op}\psi$.
Apply (3).

(5) Clearly $\Theta^{op}\subseteq\Lambda(\E)$. Assume $V\ne\{0\}$ for the
converse. The orbit of any $\psi\in S_{V^*}$ is dense in $(B^*,w^*)$
by (3). Hence every $\sigma\in\Lambda(\E)$ is weak$^*$ continuous
on $B^*$ by Exercise~\ref{ex:ellis-center}.
Thus for every $v\in V$ the functional $\sigma^*i(v)$ is weak$^*$
continuous on $B^*$. By Fact~\ref{f:functionals},
$\sigma^*i(V)\subseteq i(V)$. Hence $T=i^{-1}\sigma^*i$ is a linear
contraction on $V$ with $T^*=\sigma$, as required.
\end{proof}

\begin{exer} \label{ex:adjoint-orbit}
Let $V$ be a Banach space and $\psi\in S_{V^*}$. Show that
$\Theta(V)^{op}\psi=B_{V^*}$ iff $\psi$ attains its norm.
For $V=c_0$ and $\psi=(2^{-n})_{n\ge1}\in l_1$ show that this orbit
is norm dense in $B_{V^*}$ but is a proper subset.
\end{exer}

We now characterize reflexivity in terms of $\E(V)$.

\begin{lem} \label{l:refl}
	Let $V$ be a Banach space.
	The following conditions are equivalent:
	\ben
	\item
	$V$ is reflexive.
	\item
	$\Theta^{op}$ is compact with respect to the weak operator topology.
	\item
	The compact right topological semigroup $\E$ is semitopological.
	\item
	$\E=\Theta^{op}$.

	\item The separately continuous action of $\Theta^{op}$ on
	$(B^*,w^*)$ is WAP.
	\een
\end{lem}
\begin{proof}
The case $V=\{0\}$ is immediate. Suppose that $V\ne\{0\}$.

(1) $\Rightarrow$ (2). In the weak operator topology $\Theta$ is a
closed subset of the compact product $\prod_{v\in V}(\|v\|B,w)$,
since linearity is preserved by pointwise weak limits
(cf.~de Leeuw and Glicksberg \cite[Theorem~3.1]{LG1}).

(2) $\Rightarrow$ (1). For $v\in S_V$ the continuous map
$\Theta\to (B,w)$, $T\mapsto Tv$, is onto by Lemma~\ref{l:transit}(1).
Thus $B$ is weakly compact and $V$ is reflexive by Fact~\ref{f:ReflChar}.

(2) $\Leftrightarrow$ (4). The canonical embedding
$\Theta^{op}\hookrightarrow\E$ has dense image.

(3) $\Leftrightarrow$ (4). Use $\Lambda(\E)=\Theta^{op}$
(Lemma~\ref{l:transit}(5)).

(4) $\Rightarrow$ (5). Every member of $\Theta^{op}$ is weak$^*$
continuous on $B^*$. Apply Definition~\ref{d:WAP}(2).

(5) $\Rightarrow$ (3). Every $p\in\E$ is continuous on $B^*$, so
$q\mapsto pq$ is continuous in the topology of pointwise convergence.
\end{proof}

\nt\textbf{Remark.}\enspace
The action in (5) need not be jointly continuous even when $V$ is
a Hilbert space. For $V=l_2$ put $T_nx=\langle x,e_1\rangle e_n$
and $\psi_n=e_n^*$. Then $T_n\to0$ in the weak operator topology and
$\psi_n\to0$ in the weak$^*$ topology, whereas $T_n^*\psi_n=e_1^*$
for every $n$.

\sk
\section{Affine compactifications of dynamical systems and introversion}
\label{s:Affine}

\subsection{State spaces and affine compactifications}
\label{s:aff-def}

Let $S$ be a semitopological semigroup. As in Definition~\ref{d:coming1},
we allow separately continuous actions on the source and on the compact
target. We specify joint continuity when it is required. For an
$S_d$-space we require only continuity of the individual translations.
For affine compactifications see also \cite[\S3]{GM-AffComp13}.
An $S$-system $Q$ is an \emph{affine $S$-system} if $Q$ is a convex subset of a locally convex
vector space and each $\lambda_s\colon Q\to Q$ is affine.
A semigroup $Q$ whose underlying set is such a convex set is called an
\emph{affine semigroup} if all its left and right translations are affine.
Continuity requirements on the multiplication will be stated separately.
For every compact affine $S$-system $Q$ each element of its enveloping
semigroup is an affine self-map of $Q$, possibly discontinuous.

\begin{defin} \label{d:affinization} \
	\ben
	\item
	\cite[p. 123]{BJM} An \emph{affine semigroup compactification}
	of a semitopological semigroup $S$ is a pair $(\psi,Q)$,
	where $Q$ is a compact right topological affine semigroup and
	$\psi\colon S \to Q$ is a continuous %
	homomorphism such that $co (\psi(S))$ is dense in $Q$ and %
	$\psi(S) \subset \Lambda(Q)$.
	\item
	By an \emph{affine $S$-compactification}
	of an $S$-space $X$ %
	we mean a pair
	$(\a,Q)$, where $\a\colon X\to Q$ is a continuous $S$-map and $Q$ is a
	compact affine $S$-system with separately continuous action
	such that $\a(X)$ \emph{affinely generates} $Q$, that is \
	$\overline{co} (\a(X)) =Q$. %
	\item
	In particular, for a trivial action (or for the trivial semigroup $S$) we
	retrieve in (2) the notion of an \emph{affine compactification} of a topological space $X$.
	\een
\end{defin}

An affine $S$-compactification $\a\colon X\to Q$ induces the
semitopological $S$-compactification $\a\colon X\to Y:=\overline{\a(X)}\subset Q$ of $X$.
Of course we have $Y=\overline{\a(X)}=\a(X)$ when $X$ is compact.
In Definition~\ref{d:affinization}(1) the action $sq=\psi(s)q$ is
separately continuous by right continuity of multiplication and
$\psi(S)\subseteq\Lambda(Q)$. Thus $\psi$ is an affine
$S$-compactification of the left $S$-space $S$.

\begin{remarks} \label{r:aff-list}  \
	\ben
	\item
	For any Banach space $V$,
	$\Theta$ is an affine semitopological semigroup, $(\Theta^{op}, B^*)$ is an affine system and
	the inclusion $\Theta^{op} \hookrightarrow \E$ is
	an affine semigroup compactification.
	\item
	Every affine semigroup compactification $\psi\colon S\to Q$
	induces an operator compactification $S\to\overline{\psi(S)}$
	(Proposition~\ref{l:W=Univ}). There are semigroup compactifications
	which are not operator compactifications (Theorem~\ref{e:dist-not}).

	\item
	For every continuous %
	compact $S$-system $X$, the weak$^*$ compact unit ball
	$B^* \subset C(X)^*$ and its closed subset $P(X)$ of all
	probability measures, are continuous affine $S$-systems (Proposition \ref{bar}(2)).
	\item
	Let $(h,\a)$ be a weakly continuous Banach representation of $X$.
	Then $\a$ induces an affine $S$-compactification
	$X\to Q:=\overline{\operatorname{co}}^{w^*}\a(X)$ (Section~\ref{s:Op-env}).
	\par
	Conversely, every affine $S$-compactification $\a\colon X\to Q$ comes
	from the weakly continuous regular co-representation on the Banach space
	$V=\a^*\mathrm{A}(Q)\subseteq C(X)$,
	the \emph{affine compactification space}. This co-representation is
	strongly continuous iff $S\times Q\to Q$ is jointly continuous
	(Lemmas~\ref{aff-descr} and~\ref{cont-act}).
	\een
\end{remarks}

As in the case of compactifications of actions one defines notions of
preorder, factors and isomorphisms of affine compactifications.
More explicitly, we say that for two affine compactifications,
$\a_1\colon X \to Q_1$ \emph{dominates} $\a_2\colon X \to Q_2$ if there exists a
continuous affine map (a \emph{morphism})
$q\colon Q_1 \to Q_2$
such that $q \circ \a_1=\a_2$. Notation: $\a_1 \succeq \a_2$.
	If one may choose $q$ to be a homeomorphism then we say that
	$q$ is an \emph{isomorphism} of affine compactifications.
	Notation: $\a_2 \cong \a_1$. It is easy to see that $\a_2 \cong \a_1$ iff $\a_2 \succeq \a_1$ and $\a_1 \succeq \a_2$.

	\begin{lem} \label{l:morph}
		If $q\colon Q_1 \to Q_2$ is a morphism
		between two $S_d$-affine compactifications $\a_1\colon X\to Q_1$ and $\a_2\colon X\to Q_2$
		then $q$ is an $S$-map.
	\end{lem}
	\begin{proof}
	For each $s\in S$ the continuous affine maps $q\lambda_s$ and
	$\lambda_s q$ agree on $\a_1(X)$, hence on $Q_1$ by affine generation.
	Also $q(Q_1)$ is compact and convex and contains $\a_2(X)$, so $q$ is onto.
	\end{proof}

	Recall that for a normed unital subspace $F$ of $C(X)$ the
	\emph{state space} %
	of $F$ is the $w^*$-compact subset  %
	$$M(F):=\{\mu \in F^*: \ \|\mu\|=\mu(\textbf{1})=1\}$$ of all \emph{means}
	on $F$. If in addition $F \subset C(X)$ is a subalgebra, we denote
	by $MM(F)$ the compact set of all multiplicative means on $F$. %
	For a compact space $X$ and for $F=C(X)$ the %
	state space $M(C(X))$ is the space of all probability measures on $X$ which we denote as usual by $P(X)$.

	\begin{lem} \label{l:state} (See \cite{Ph,BJMo,BJM}.)
	Let $X$ be a nonempty topological space and $F$ a unital linear
	subspace of $C(X)$ with the supremum norm.
		\ben
		\item State space $M(F)$ is convex and weak$^*$ compact in the dual $F^*$ of $F$.
		\item The map
		$\delta\colon X \to M(F), \ \delta(x)(f)=f(x),$ is
		weak$^*$ continuous, and its image $\delta(X)$ affinely generates
		$M(F)$ (i.e. $\overline{co}^{w^*}(\delta(X)) = M(F)$).
		\item
		Every $\mu \in F^*$ is a finite linear combination of members of $M(F)$.
		\item
		If $F \subset C(X)$ is a subalgebra then $\delta(X)$ is dense in $MM(F)$.
		\een
	\end{lem}
	\begin{proof}
	(1) $M(F)=\{\mu\in B_{F^*}:\mu(\mathbf1)=1\}$.
	For (2), weak$^*$ continuity is clear. Separation of a mean from the
	weak$^*$ closed convex hull of $\delta(X)$ would give some $f\in F$
	with $\mu(f)>\sup_X f$, which is impossible since means are positive.
	Indeed, for $0\leq g\leq\mathbf1$ we have $\mu(\mathbf1-g)\leq1$.

	(3) The compact convex set $\operatorname{co}(M(F)\cup(-M(F)))$
	is the dual unit ball by separation, since $\delta(X)$ is norming.

	(4) If a multiplicative mean $\mu$ were outside $\overline{\delta(X)}$,
	some finite sum $\sum_i(f_i-\mu(f_i)\mathbf1)^2$ would be bounded
	away from zero on $X$, whereas its value under $\mu$ is zero.
	\end{proof}

	Thus $\delta\colon X \to M(F)$ is an affine compactification of $X$. We call it the
	\emph{canonical $F$-affine compactification} of $X$. The induced
	compactification $\delta\colon X \to \overline{\delta(X)}=Y$
	is said to be the \emph{canonical $F$-compactification} of $X$.  By
	Stone-Weierstrass theorem it follows that %
	$C(Y)$ is naturally isometrically isomorphic to $\Acal_{\delta}:=\lan F \ran$,
	the closed unital subalgebra of $C(X)$ generated by $F$. %

	For every compact convex subset $Q$ of a locally convex vector space $V$ we denote by
	$\mathrm{A}(Q)$ the Banach unital subspace of $C(Q)$ consisting of
	the affine continuous functions on $Q$.
	Of course $f|_Q\colon Q \to \R$ is affine and continuous for every $f \in V^*$.
	So by the Hahn-Banach theorem $\mathrm{A}(Q)$ always separates points of $Q$.
	It is well known
	(see \cite[Cor. 4.8]{AsEl}) that the subspace $$\mathrm{A}_0(Q):=\{f|_Q +c : \ \  \ f \in V^*, \ c \in
	\R \}$$ is uniformly dense in $\mathrm{A}(Q)$. If $V$ is a Banach space then by Fact \ref{f:functionals}
	every $w^*$-continuous functional on $V^*$ is the evaluation at some point $v \in V$.
	This implies the following useful lemma.
	\begin{lem} \label{l:dense}
		For every Banach space $V$ and a weak$^*$ compact convex set $Q \subset V^*$
		the subspace
		$$\mathrm{A}_0(Q):=\{\tilde{v}|_Q +c : \   v \in V, \ c \in
		\R \} = r_Q(V)+\R \cdot \textbf{1}$$
		is uniformly dense in $\mathrm{A}(Q)$,
		where $\tilde{v}(\varphi)=\lan v,\varphi \ran$ and $r_Q\colon V \to C(Q)$ is the restriction operator.
	\end{lem}

	Next we classify the affine compactifications of a topological space
	$X$ in terms of unital closed subspaces of $C(X)$,
	in the spirit of the Gelfand-Kolmogoroff theorem. %
	At least for compact spaces $X$ and point-separating subspaces
	$F \subset C(X)$ versions of Lemma \ref{aff-descr} below
	can be found in several classical sources.
	See for example \cite[Ch. 6]{Ph}, \cite[Ch. 6, \S 29]{Choquet}, \cite[Theorem II.2.1]{Alf},
	\cite[Ch. 6, \S  23]{Sem}, \cite[Ch. 1, \S 4]{AsEl}.
	For affine bi-compactifications of transformation semigroups it remains true in a suitable setting, \cite[Remark 3.2]{JP}.

	\begin{lem} \label{aff-descr}
		Let $X$ be a topological space. The assignment $\Upsilon\colon F
		\mapsto \delta_F$, where $\delta_F\colon X \to M(F)$ is the canonical
		$F$-affine compactification, defines an order preserving  bijective correspondence between the collection of
		unital Banach subspaces $F$ of $C(X)$ and the collection of
		affine compactifications of $X$ (up to equivalence).
		In the converse direction, to every
		affine compactification $\a\colon X \to Q$ corresponds the unital Banach subspace
		$F:=A(Q)|_X \subset C(X)$ (called the \emph{affine
			compactification space}). Then the canonical affine
		compactification $\delta_F\colon X \to M(F)$ is affinely equivalent to
		$\a\colon X \to Q$.
	\end{lem}
	\begin{proof}
Given $\a\colon X\to Q$, the pullback $\a_{\sharp} u=u\circ\a$ is isometric on
$\mathrm{A}(Q)$ since $\a(X)$ affinely generates $Q$. Put
$F=\a_{\sharp}\mathrm{A}(Q)$. The formula $e(q)(\a_{\sharp}u)=u(q)$ defines a
continuous affine map $e\colon Q\to M(F)$, since each $e(q)$ has
norm one and preserves constants. It is injective since $\mathrm{A}(Q)$
separates points. Moreover, $e\a=\delta_F$, so the compact convex set
$e(Q)$ is all of $M(F)$ by Lemma~\ref{l:state}(2).

Conversely, $(\delta_F)_\sharp\mathrm{A}(M(F))=F$ for every closed unital
subspace $F\subseteq C(X)$. Indeed, the evaluations on $M(F)$ pull
back to the members of $F$ and are uniformly dense in
$\mathrm{A}(M(F))$ by Lemma~\ref{l:dense}.

Domination of affine compactifications gives inclusion of their
spaces by pullback. Conversely, for $F_1\subseteq F_2$ restriction
of means maps $M(F_2)$ onto $M(F_1)$ by Lemma~\ref{l:state}(2)
and carries $\delta_{F_2}$ to $\delta_{F_1}$.
	\end{proof}

	\begin{cor} \label{c:bar}
		For every compact space $X$ the Banach space $C(X)$
		determines the universal (greatest) affine compactification
		$\delta\colon X\to P(X)=M(C(X))$.
		For every affine compactification $\a\colon X\to Q$ there is a unique
		continuous affine surjection $b\colon P(X)\to Q$, called the
		\emph{barycenter map}, such that $b\circ\delta=\a$.
	\end{cor}

	Next we deal with affine compactifications of $S$-systems.

	\begin{lem} \label{cont-act}
		Assume that $X$ is endowed with a semigroup action $S \times X \to X$ with continuous translations, i.e.,
		$X$ is an $S_d$-space.
		Let $\a\colon X \to Q$ be an affine compactification of
		the $S_d$-space $X$.
		Denote by $F$ the corresponding affine compactification space.
		\ben
		\item
		$S \times Q \to Q$ is naturally topologically $S$-isomorphic to the %
		action $S \times M(F) \to M(F)$.
		\item $S \times Q \to Q$ is separately continuous iff $F \subset \mathrm{WRUC}(X)$. %
		\item $S \times Q \to Q$ is continuous iff $F \subset \mathrm{RUC}(X)$.
		\een
	\end{lem}
	\begin{proof} (1) All the translations $\lambda_s\colon X \to X$ are continuous and
		$F=\mathrm{A}(Q)|_X$ is an $S$-invariant subset of $C(X)$.
		So it is clear that the natural dual action $S \times F^* \to F^*$ is well defined and that every translation
		$\lambda_s\colon F^* \to F^*$ is weak$^*$ continuous.
		Now observe that $S \times M(F) \to M(F)$ is a restriction of the action $S \times F^* \to F^*$.
		Since $X \to Q$ and $X \to M(F)$ are $S_d$-affine compactifications and
		the evaluation map $e\colon Q \to M(F)$ from the proof of Lemma \ref{aff-descr} is an isomorphism
		of affine compactifications, we obtain by Lemma \ref{l:morph} that $e\colon Q \to M(F)$ is an $S$-map.

		(2) Separate continuity amounts to the continuity of
		$s\mapsto\mu(fs)$ for all $f\in F$ and $\mu\in M(F)$.
		By Lemma~\ref{l:state}(3) and Hahn--Banach this is precisely weak
		continuity of the orbit maps into $C(X)$.

		(3) If the action on $M(F)$ is jointly continuous, compactness and
		$\|fs-ft\|=\sup_{\mu\in M(F)}|\mu(fs)-\mu(ft)|$ give norm continuity
		of $s\mapsto fs$ for every $f\in F$. Conversely, use
		$|\mu(fs)-\nu(ft)|\leq\|fs-ft\|+|(\mu-\nu)(ft)|$ at $(t,\nu)$.
	\end{proof}

	\begin{prop} \label{bar} \
		\ben
		\item
		If $X$ is an $S$-space then the same
		assignment $\Upsilon$, as in Lemma \ref{aff-descr}, establishes an order preserving bijection between the collection of
		$S$-invariant unital Banach subspaces $F$ of $\mathrm{WRUC}(X)$ and
		(equivalence classes of) $S$-affine compactifications of the $S$-system $X$.
		Furthermore, the subspaces of $\mathrm{RUC}(X)$ correspond exactly to the $S$-affine
		compactifications $X \to Q$ with continuous actions $S \times Q \to Q$.
		\item
		Let $X$ be a compact $S$-system and $\delta\colon X\to P(X)=M(C(X))$ the
		universal affine compactification of the space $X$.
		\begin{itemize}
			\item [(a)] For every $S_d$-affine compactification $\a\colon X \to Q$ the barycenter map $b\colon P(X) \to Q$ is an $S$-map.
			\item [(b)] $S \times P(X) \to P(X)$ is separately continuous iff $C(X)=\mathrm{WRUC}(X)$ (iff $X$ is $\mathrm{WRUC}$).
			\item [(c)] $S \times X \to X$ is continuous iff $S \times P(X) \to P(X)$ is continuous iff $C(X)=\mathrm{RUC}(X)$.
		\end{itemize}
		\een
	\end{prop}
	\begin{proof}
		(1) Use Lemma \ref{cont-act}.

		(2) For (a) apply Lemma~\ref{l:morph} and Corollary~\ref{c:bar}.
		For (b) and (c) use Lemma~\ref{cont-act} and the embedding $\delta$.
	\end{proof}

	\begin{remark} \label{r:affAnd} \
		\ben
		\item
		As we already mentioned every $S$-affine compactification $\a\colon X \to Q$ leads to the induced
		semitopological $S$-compactification $\a_0\colon X\to Y:=\overline{\a(X)}$ of $X$.
		the affine compactification space $F:=A(Q)|_X \subset C(X)$
		generates the induced compactification algebra $\A$ of $\a_0$. That is, $\langle F \rangle=\A$.
		Indeed, affine continuous functions on $Q$ separate the points.
		Hence, by Stone-Weierstrass theorem $A(Q)|_Y$ generates $C(Y)$.
		It follows that $\a_0^*(A(Q)|_Y)=F$ generates $\a_0^*(C(Y))=\A$, where $\a_0^*\colon C(Y) \to C(X)$ is the induced map.
		\item
		For a weakly continuous co-representation $h\colon S\to\Theta(V)$
		on a Banach space $V$ consider
		\[
		 j_h\colon S\to Q:=\overline{\operatorname{co}}(j_h(S))\subseteq\E(V),
		 \qquad j_h(s)=h(s)^*|_{B^*}.
		\]
		Since $\operatorname{co}(j_h(S))$ is a subsemigroup of
		$\Theta^{op}=\Lambda(\E(V))$, its closure is a semigroup.
		We call $j_h\colon S\to Q$ a \emph{standard affine semigroup compactification}.
		Every affine semigroup compactification can be obtained in this way
		(see Proposition \ref{l:W=Univ}(2)).
		\item
		More generally, let $j_h\colon S\to P=\overline{j_h(S)}$ be an operator
		compactification on a locally convex space $V$ as in Section~\ref{s:OCandW}.
		Then $j_h\colon S\to Q:=\overline{\operatorname{co}}(j_h(S))\subseteq L(V^*_\beta)$
		is an affine semigroup compactification. Indeed, the convex hull of
		$h(S)$ is still equicontinuous and closed under multiplication.
		The compactness and topological center arguments of Section~\ref{s:OCandW}
		therefore apply to its adjoints.
		Its affine compactification space $j_h^*\mathrm{A}(Q)$ coincides with
		the coefficient space $M_h$. Indeed, the weak$^*$ operator topology
		is defined by the coordinates
		$\widetilde m(v,\psi)(p)=\langle v,p\psi\rangle$.
		Thus every continuous linear functional for this topology is a finite
		linear combination of the coordinates.
		By the affine density result preceding Lemma~\ref{l:dense}, their
		linear span together with the constants is uniformly dense in
		$\mathrm{A}(Q)$. Pulling back by $j_h$ gives the assertion, since
		$j_h^*$ is isometric on $\mathrm{A}(Q)$.
		\een
	\end{remark}

	\subsection{Cyclic affine $S$-compactifications}
	\label{s:cyclAff}

	  We now extend the construction in Section~\ref{s:cyclic}
	  to affine compactifications of semigroup actions
(cf.~\cite[\S3.2]{GM-AffComp13}).

Let $X$ be a (not necessarily compact) $S$-space and $f\in C(X)$.
As in the proof of Lemma~\ref{l:classes}, use $S^1=S$ for a monoid
and otherwise adjoin an isolated identity $e$ acting trivially on $X$.
Put $\Acal_f=\langle fS^1\rangle$, the smallest closed unital
$S$-subalgebra of $C(X)$ containing $f$. The corresponding Gelfand
compactification $\a_f\colon X\to|\Acal_f|$ is called the
\emph{cyclic compactification} induced by $f$. At first we consider
it as an $S_d$-compactification. If $f\in\RUC(X)$, it is the smallest
$S$-compactification with jointly continuous action on the compact
target from which $f$ comes.

We call $\Acal_f$ and $X_f=|\Acal_f|$ the \emph{cyclic $S$-algebra}
and the \emph{cyclic $S$-system} of $f$, respectively. A compact
$S$-system $X$ is \emph{cyclic} if it is topologically $S$-isomorphic
to $X_f$ for some $f\in C(X)$.

	One may obtain $\a_f$ by restricting the codomain of a cyclic affine compactification.

	Consider $V_f:=\overline{\operatorname{sp}}^{norm}(fS^1\cup\{\mathbf1\})$,
	the smallest closed unital $S$-subspace of $C(X)$ containing $f$.
	We have the canonical affine $S_d$-compactification
	$\delta_f\colon X\to M(V_f)\subseteq V_f^*$
	given by $\delta_f(x)(\varphi)=\varphi(x)$ for $\varphi\in V_f$,
	which we call the \emph{cyclic affine $S$-compactification}\index[t]{cyclic affine compactification} of $X$. %
	For $f\in\mathrm{WRUC}(X)$ this is an affine $S$-compactification
	by Proposition~\ref{bar}(1).
	Put $I=[-\|f\|,\|f\|]$. We realize both compactifications in $I^{S^1}$
	with the pointwise topology. The left action on $\R^{S^1}$ is given by
	$(s\omega)(t)=\omega(ts)$ for $s\in S$ and $t\in S^1$.

	\begin{lem} \label{l:f-introtype} \
		\ben
		\item The map $T_f\colon V_f^*\to l_\infty(S^1)$ given by
		$T_f(\psi)(t)=\psi(ft)$ is a bounded linear $S$-map, continuous
		from the weak$^*$ topology to the pointwise topology. If
		$f\in\mathrm{WRUC}(X)$, its range lies in $C(S^1)$.
		\item
		The restriction $T_f\colon M(V_f)\to Q_f:=T_f(M(V_f))\subseteq I^{S^1}$
		is an isomorphism of the affine $S_d$-compactifications $\delta_f$
		and $\pi_f:=T_f\circ\delta_f\colon X\to Q_f$, where
		$\pi_f(x)(t)=f(tx)$.
		\item
		For $X_f:=\overline{\pi_f(X)}^{\,p}$ we have
		$Q_f=\overline{\operatorname{co}}^{\,p}(X_f)$. The map
		$\pi_f\colon X\to X_f$ obtained by restricting the codomain
		is isomorphic to $\a_f\colon X\to|\Acal_f|$ as an $S_d$-compactification.
		\een
	\end{lem}
	\begin{proof}
	(1) Clearly $\|T_f(\psi)\|\leq\|\psi\|\|f\|$, and each coordinate
	is weak$^*$ continuous. Equivariance follows from
	$T_f(s\psi)(t)=\psi(f(ts))=(sT_f(\psi))(t)$.
	For $f\in\mathrm{WRUC}(X)$ use weak continuity of $t\mapsto ft$.

		(2)
		Two means agreeing on all $ft$, $t\in S^1$, also agree on $\mathbf1$,
		hence on $V_f$. Thus $T_f$ is injective on $M(V_f)$ and the assertion
		follows by compactness.

		(3) The convex hull assertion follows from Lemma~\ref{l:state}(2)
		by applying $T_f$. The coordinate functions on $X_f$ separate
		points and pull back to the functions $ft$, $t\in S^1$.
		Thus $\pi_f^*C(X_f)=\Acal_f$ by Stone--Weierstrass.
	\end{proof}

	\begin{remark} \label{r:cycl-comes}  \
		\ben
		\item
		Evaluation at $e$ gives $f=\tilde f\circ\pi_f$, where
		$\tilde f=\widehat e|_{X_f}$ and $\widehat t(\omega)=\omega(t)$.
		The universal property of $\pi_f$ is given in Lemma~\ref{l:Prop} below.
		\item The family $\widehat e S^1=\{\widehat t:t\in S^1\}$ separates
		points of $Q_f$. Hence $\tilde f S^1$ separates points of $X_f$ and
		$(X_f)_{\tilde f}$ is naturally isomorphic to $X_f$.
		\item
		The action on $X_f$ is separately continuous iff $f\in\mathrm{RMC}(X)$
(see Definition~\ref{d:coming1} and Lemma~\ref{l:classes}(1)).
		By Lemma~\ref{cont-act}, separate continuity on $Q_f$ is equivalent
		to $f\in\mathrm{WRUC}(X)$, since the affine compactification space
		is $V_f$. Joint continuity on either $X_f$ or $Q_f$ is equivalent
		to $f\in\RUC(X)$.
		Thus for $f\in\mathrm{RMC}(X)$ the set $X_f$ lies in $C(S^1)$,
		but its pointwise closed convex hull $Q_f$, taken in $I^{S^1}$,
		may contain discontinuous functions.
		Indeed, $\mathrm{WRUC}(X)$ can be strictly smaller than
		$\mathrm{RMC}(X)$ (see \cite[p.~219]{BJM}). For instance, take
		$X=G$ and $f(T_{a,u})=u(0)$ in the counterexample following
		Proposition~\ref{p:factorOC}. Averages of $\pi_f(T_{a,0})$ over
		$a$ supported on the first $n$ coordinates converge pointwise to
		$T_{b,u}\mapsto\int_K u\,d\lambda$, where $\lambda$ is Haar probability
		on $K$. Indeed, each $u$ depends on finitely many coordinates.
		This limit is discontinuous at the identity by the same clopen set
		argument.
		However by Lemma \ref{l:classes} we know that $\mathrm{WRUC}(X)=\mathrm{RMC}(X)$ in many natural cases.
		Also, $\Tame_{s.c}(X) \subset \mathrm{WRUC}(X)$ for every $S$-system $X$ by
		Proposition \ref{p:tame-is-wruc2} below.
	\item Every compact separately continuous $S$-space $X$ embeds
	equivariantly in $\prod_{f\in C(X)}X_f$, since the maps $\pi_f$
	separate points. If $X$ is WRUC-compatible, all the corresponding
	$Q_f$ have separately continuous actions. For a jointly continuous
	action on $X$ all these actions are jointly continuous.
		\een
	\end{remark}

	\begin{lem} \label{l:prop}
		Let $V$ be a closed unital $S$-invariant subspace of $\mathrm{WRUC}(X)$
		and $f\in V$ (cf.~\cite[Lemma~3.13]{GM-AffComp13}).
For $\mu\in V^*$ or $\mu\in V_f^*$ write $m(f,\mu)(t)=\mu(ft)$,
$t\in S^1$. Then
		\ben
\item $X_f=\overline{\pi_f(X)}^{\,p}=\overline{m(f,\delta_f(X))}^{\,p}$.
\item $Q_f=m(f,M(V_f))=m(f,M(V))=\overline{\operatorname{co}}^p(X_f)$.
		\item If $X=S$ with its left regular action and $S$ is a monoid,
		then $X_f=\overline{Sf}^{\,p}$.
		\een
	\end{lem}
	\begin{proof}
		For (1) and (2) apply Lemma~\ref{l:f-introtype} and observe that
		restriction maps $M(V)$ onto $M(V_f)$ by Hahn--Banach.
		For (3) use $\pi_f(s)(t)=f(ts)=(sf)(t)$.
	\end{proof}

\begin{lem} \label{l:Prop}
	Let $\ga\colon X\to Y$ be an $S$-compactification and $f\in C(X)$.
	\ben
	\item For $\bar f\in C(Y)$ we have $f=\bar f\circ\ga$ iff there exists
	a continuous onto $S$-map $q\colon Y\to X_f$ such that
	$\bar f=\tilde f\circ q$ and the following diagram commutes
	\begin{equation*}
		\xymatrix { X \ar[d]_{f}  \ar[dr]^{\pi_f} \ar[r]^{\ga} & Y
			\ar[d]^{q} \\
			\R	& \ar[l]_{\widetilde{f}} X_f }
	\end{equation*}

	\item The map $q$ in (1) is an isomorphism of $S$-compactifications
	iff $\bar f S^1$ separates points of $Y$.
	\een
\end{lem}
\begin{proof}
	If $f=\bar f\circ\ga$, put $q(y)(t)=\bar f(ty)$ for $t\in S^1$.
	This defines a continuous $S$-map into $I^{S^1}$ with
	$q\circ\ga=\pi_f$. Since $\ga(X)$ is dense, $q(Y)=X_f$.
	Evaluation at $e$ gives $\bar f=\tilde f\circ q$. The converse follows
	from the diagram. Finally, $q$ is injective iff its coordinates
	separate points of $Y$.
\end{proof}

	\subsection{Introversion and semigroups of means}

	In this subsection let $S$ be a semitopological semigroup. We assume that $F$ is a
	normed
	unital subspace of $C(S)$. Suppose also that $F$ is
	left translation invariant, that is, the function
	$(L_sf)(x)=f(sx)$
	belongs to $F$ for every $(f,s) \in F \times S$. Then the dual
	action $S \times M(F) \to M(F)$ is well defined and each
	$s$-translation, being the restriction of the adjoint operator
	$L_s^*$, is continuous on $M(F)$. Recall that
	$m(f,\varphi)(s)=\varphi(L_sf)$ for $\varphi\in F^*$.

	We recall the fundamental definition of introverted subspaces which
	was introduced by M.M. Day. We follow \cite{BJMo,BJM}.

	\begin{defin}\label{def-day} (M.M. Day)
		\ben
		\item $F$ is \emph{left introverted}
		if $m(F,F^*) \subset F$ (equivalently by Lemma \ref{l:state}(3) this means that
		$m(F,M(F)) \allowbreak \subset F$).
		\item
		When $F$ is an algebra then $F$ is said to be \emph{left
			m-introverted} if $m(F,MM(F)) \allowbreak \subset F$.

		\nt We usually say simply \emph{introverted} for \emph{left introverted}.
		\een
	\end{defin}

	\begin{fact} \label{f:product} (Evolution product (in the sense of J.S. Pym) \cite{BJMo}, \cite[Ch.2.2]{BJM}).
		\ben
		\item
		If $F$ is an %
		introverted closed subspace of $C(S)$ then $F^*$ is a
		Banach algebra under the dual space norm and multiplication
		$(\mu, \varphi) \mapsto \mu \odot \varphi$, where
		$$
		(\mu \odot \varphi) (f): = \mu (m(f,\varphi))
		\ \ (f \in F).
		$$
		Furthermore, with respect to the weak$^*$ topology, $F^*$ is a right topological
		affine semigroup, $(M(F), \odot)$ is a compact right topological
		affine subsemigroup, \allowbreak $co(\delta(S)) \subset \Lambda(M(F))$
		and $\delta\colon S \to M(F)$ is an affine semigroup compactification.
		\item
		If $F$ is an m-introverted closed subalgebra of $C(S)$, the same
		formula defines a multiplication on $MM(F)$ making it a compact
		right topological semigroup. Furthermore, $\delta\colon S\to MM(F)$
		is a right topological semigroup compactification. If $F$ is also
		introverted, then $MM(F)$ is a subsemigroup of $(M(F),\odot)$.
		See also subsection \ref{s:p-univ} below for another view of m-introverted algebras as the algebras corresponding to enveloping semigroups.
		\een
	\end{fact}
	\begin{proof}
	In (1) we have $\|m(f,\varphi)\|\leq\|f\|\|\varphi\|$.
	For a mean $\varphi$ the map $f\mapsto m(f,\varphi)$ is positive
	and unital. In (2) it is also multiplicative for $\varphi\in MM(F)$.
	In both cases $m(m(f,\varphi),\mu)=m(f,\mu\odot\varphi)$ gives
	associativity. Right translations are weak$^*$ continuous by the formula
	for the product, and $\delta_s\odot\varphi=L_s^*\varphi$.
	Now use Lemma~\ref{l:state}.
	\end{proof}

	\nt In (2) m-introversion alone does not give a product on all means.
	The formula requires $m(f,\varphi)\in F$ for the second factor $\varphi$
	(cf.~\cite[Fact~3.15(2)]{GM-AffComp13}, arXiv version).
	See also Theorem~\ref{e:dist-not}(2) below.

	The following result shows that %
	the m-introverted algebras and %
	introverted subspaces of $C(S)$
	correspond to
	the semigroup compactifications, and affine
	semigroup compactifications of $S$
	respectively (compare Proposition \ref{bar}).

	\begin{fact} \label{f:adm} Let $S$ be a semitopological semigroup.
	Uniqueness below is understood up to equivalence.
		\ben
		\item \cite[p. 108]{BJM}
		If $(\psi, K)$ is a semigroup compactification of $S$
		then $\psi^* C(K)$
		is an %
		m-introverted closed subalgebra of $C(S)$. Conversely, if $F$ is an %
		m-introverted closed subalgebra of $C(S)$ then there exists a
		unique
		semigroup compactification $(\psi,K)$ of $S$ such that $\psi^*
		C(K)=F$. Namely
		the canonical semigroup compactification $\delta\colon S \to MM(F)$.
		\item \cite[p. 123]{BJM}
		If $(\psi,K)$ is an affine semigroup compactification
		of $S$ then $\psi^* \mathrm{A}(K)$ is an %
		introverted closed subspace
		of $\mathrm{WRUC}(S)$. Conversely, if $F$ is an %
		introverted closed subspace
		of $\mathrm{WRUC}(S)$ then there exists a unique
		affine semigroup compactification $(\psi,K)$ of $S$ such that
		$\psi^* \mathrm{A}(K)=F$. Namely
		the canonical affine semigroup compactification $\delta\colon S \to M(F)$.
		\een
	\end{fact}

	\begin{proof}
	(1) Identify $K$ with $MM(F)$ for $F=\psi^*C(K)$.
	If $f=\tilde f\circ\psi$ and $q\in K$, then
	$m(f,q)(s)=\tilde f(\psi(s)q)$ belongs to $F$ by continuity of
	right translation by $q$. The converse follows from
	Fact~\ref{f:product}(2) and Stone--Weierstrass.

	(2) Put $F=\psi^*\mathrm{A}(K)$ and identify $K$ with $M(F)$
	by Lemma~\ref{aff-descr}. Now $p\mapsto\tilde f(pq)$ is continuous
	and affine for every $\tilde f\in\mathrm{A}(K)$, so the same formula
	gives $m(F,M(F))\subseteq F$. Moreover $F\subseteq\mathrm{WRUC}(S)$
	by Lemma~\ref{cont-act}. Conversely, apply Fact~\ref{f:product}(1)
	and Lemma~\ref{aff-descr}. In both cases the formula for $m(f,q)$
	recovers the original multiplication under the indicated identification.
	\end{proof}

	\begin{remark} \label{r:introInWRUC}
		\cite[p. 123 and p. 172]{BJM} $\mathrm{WRUC}(S)$ is the largest introverted subspace of $C(S)$.  %
	Indeed, if $F$ is introverted, $s\mapsto\varphi(fs)$ is continuous
	for every $f\in F$ and $\varphi\in F^*$. Thus $F\subseteq\mathrm{WRUC}(S)$.
	Conversely, for $\varphi\in\mathrm{WRUC}(S)^*$ the bounded linear map
	$f\mapsto m(f,\varphi)$ from $\mathrm{WRUC}(S)$ to $C(S)$ commutes
	with left translations. It therefore carries weakly continuous orbit
	maps to weakly continuous orbit maps.
	\end{remark}

	The next proposition demonstrates the universality of the standard operator affine semigroup compactifications.

	\begin{prop} \label{l:W=Univ} \
		\ben
		\item
		If $S$ is a monoid, then for every introverted closed unital
		subspace $F$ of $C(S)$ there exists a natural $\operatorname{co}(\delta(S))$-admissible
		affine embedding $M(F) \hookrightarrow \E(F)$ of right topological compact affine semigroups.
		\item
		Every affine semigroup compactification $\a\colon S \to Q$
		is equivalent to a standard operator affine semigroup compactification $\a'\colon S \to Q' \subset \E(V)$ for some Banach space $V$.
		\een
	\end{prop}
	\begin{proof}
		(1) The following natural map
		$$
		i\colon M(F)\to\E(F),\qquad i(m)(\varphi)=m\odot\varphi
		\quad(\varphi\in B_{F^*})
		$$
		is the desired embedding, where $m\odot\varphi$ is the evolution
		product (Fact~\ref{f:product}(1)). Indeed,
		$\|m\odot\varphi\|\leq\|\varphi\|$, so $i(m)$ maps the ball to itself.
		This map is continuous and affine, and associativity makes it a
		homomorphism. Since $i(\delta_s)=L_s^*|_{B_{F^*}}$, we have
		\[
		 i(M(F))=\overline{\operatorname{co}}\,i(\delta(S))\subseteq\E(F)
		\]
		by Lemma~\ref{l:state}(2). The convex hull of $i(\delta(S))$ lies
		in $\Theta(F)^{op}=\Lambda(\E(F))$, as required for admissibility.
		Finally $i(m)(\delta_e)=m$, proving injectivity.

		(2) Put $F=\a^*\mathrm{A}(Q)$. By Fact~\ref{f:adm}(2), $F$ is
		introverted and contained in $\mathrm{WRUC}(S)$. For a monoid
		apply (1) to the weakly continuous regular co-representation on $F$.

		If $S$ has no identity, put $F^1=\{g\in C(S^1):g|_S\in F\}$,
		with the adjoined identity isolated. This space is introverted.
		Indeed, for $\varphi=\varphi_0+c\delta_e\in(F^1)^*$, where
		$\varphi_0\in F^*$ acts by restriction, we have
		$m(g,\varphi)|_S=m(g|_S,\varphi_0)+c\,g|_S$.
		The adjoint of restriction embeds $M(F)$ into $M(F^1)$ as the
		closed convex hull of the evaluations at $s\in S$, preserving
		the product by the same formula. Apply (1) to $F^1$ and restrict
		the regular co-representation to $S$.
	\end{proof}

	\subsection{Point-universality of systems}
	\label{s:p-univ}

Let $S$ be a semitopological monoid with identity $e$.
For a compact separately continuous $S$-system $(X,x_0)$ with
$X=\overline{Sx_0}$ consider the natural semitopological $S$-compactification
map $j_{x_0} \colon S \to X, s \mapsto sx_0$ and the corresponding
Banach algebra embedding $j_{x_0}^* \colon C(X) \hookrightarrow C(S)$. Denote $\mathcal{A}(X,x_0)=j_{x_0}^*(C(X))$.
The enveloping semigroup $(E(X),e)$
is always a point-transitive (separately continuous) $S$-space.
Hence, $\mathcal{A}(E(X),e)$ is well defined and $E(X) \to X, p \mapsto px_0$ is the
natural surjective $S$-map.
Clearly $\mathcal{A}(X,x_0) \subset \mathcal{A}(E(X),e)$.

\sk

\begin{defin} \label{d:point-universal} (cf.~\cite[Definition~2.5]{GM-hns06})
An $S$-ambit $(X,x_0)$ is said to be \emph{point-universal} if
for every $x\in X$ there is a continuous $S$-map
	$\pi_x\colon (X,x_0)\to(\overline{Sx},x)$.
	A closed unital $S$-subalgebra $\Acal\subseteq\mathrm{RMC}(S)$
	is \emph{point-universal} if the corresponding $S$-ambit
	$(S^{\Acal},u_{\Acal}(e))$ is point-universal.
\end{defin}

For groups see \cite[Propositions~2.6--2.8]{GM-hns06} and
\cite[Lemma~3.3]{GM-NewAlg08} for (1)--(5). For the connection
with m-introversion in the monoid setting see
\cite[\S3.4]{GM-AffComp13}. We give the argument for all six conditions.

\begin{lem} \label{l:pu}
	Let $(X,x_0)$ be a compact separately continuous $S$-system with
	$X=\overline{Sx_0}$, where $S$ is a semitopological monoid. The following
	conditions are equivalent: \ben
	\item
	The system $(X,x_0)$ is point-universal.
	\item
	The orbit map $j_{x_0}\colon S\to X$, $s\mapsto sx_0$, is a right
	topological semigroup compactification of $S$.
	\item
	$(X,x_0)$ is isomorphic as a pointed $S$-system to
	$(E(X),j(e))$, where $j(s)=\lambda_s$.
	\item
	$\Acal(X,x_0) = \bigcup_{x \in X} \Acal (
	{\cls}(Sx), x)$.
	\item
	$X_f\subseteq\Acal(X,x_0)$ for every $f\in\Acal(X,x_0)$.
	\item The algebra $\Acal(X,x_0)$ is m-introverted.
	\een
\end{lem}
\begin{proof}
(1) $\Rightarrow$ (3). For every $p\in E(X)$ and $x\in X$ we have
$px=\pi_x(px_0)$ by taking pointwise limits of translations.
Thus $p\mapsto px_0$ is injective, hence a pointed isomorphism.

(3) $\Rightarrow$ (2) follows by transporting the multiplication of
$E(X)$ to $X$. For (2) $\Rightarrow$ (1) use right translation
by $x$, whose image is $\overline{Sx}$.

(1) $\Leftrightarrow$ (4). The map $\pi_x$ exists iff the orbit
compactification at $x$ is a factor of $j_{x_0}$, equivalently
$\Acal(\overline{Sx},x)\subseteq\Acal(X,x_0)$. The term $x=x_0$
gives equality in (4).

(2) $\Leftrightarrow$ (6) is Fact~\ref{f:adm}(1).
For (5) $\Leftrightarrow$ (6), put $\Acal=\Acal(X,x_0)$ and identify
$X$ with $MM(\Acal)$. If $f=H\circ j_{x_0}$, $H\in C(X)$, then
\[
 X_f=\{s\mapsto H(sx):x\in X\}
     =\{m(f,\mu):\mu\in MM(\Acal)\}.
\]
Indeed, the first set on the right is the pointwise closure of $Sf$,
by density of $Sx_0$ and continuity of the translations.
\end{proof}

In particular, every right topological semigroup compactification
$\nu\colon S\to P$ gives a point-universal $S$-ambit $(P,\nu(e))$.
In the dynamical case the action on $P$ is jointly continuous and
$\Acal(P,\nu(e))\subseteq\RUC(S)$.

	\sk
	\section{Operator enveloping semigroups}
	\label{s:Op-env}

Unless otherwise stated, $S$ is a semitopological monoid, its identity
acts identically and the actions are separately continuous. For a weakly
continuous Banach co-representation the dual ball action is separately
continuous. A strongly continuous co-representation gives a jointly
continuous action (Section~\ref{s:OCandW}).

	\subsection{The notion of E-compatibility}
	\label{s:motivation}

For a compact $S$-space $X$, the Dirac measures embed $X$ into the
compact convex space $P(X)$ of probability measures. The induced affine
action on $P(X)$ is separately continuous precisely when $X$ is
WRUC-compatible (Proposition~\ref{bar}(2)). It always defines an
$S_d$-action.

By the Riesz representation theorem $P(X)$ lies in the weak$^*$ compact
dual ball $B^*$ of $C(X)$. The inclusions $X\subseteq P(X)\subseteq B^*$
induce the restriction homomorphisms
	$$
	E(B^*) \to E(P(X)) \to E(X).
	$$
	The first homomorphism $E(B^*) \to E(P(X))$ is always an isomorphism (Lemma \ref{l:state}(3)).
When is the second homomorphism an isomorphism? K\"ohler
\cite[pp.~181--182]{Ko} attributes the question to Pym \cite{Pym90}.
Following \cite[Definition~1.6]{Gl-tame}, we call a WRUC-compatible
system with this property \emph{injective} (Definition~\ref{d:inj}).
Immervoll \cite{Imm} gave a non-injective action of an uncountable
semigroup of continuous self-maps of $[0,1]$. For cascades,
Glasner \cite[Theorem~1.7]{Gl-tame} showed that every minimal distal
metric system which fails to be equicontinuous is non-injective.

For an affine $S$-compactification $\a\colon X\to Q$ put
$Y=\overline{\a(X)}$. If $X$ is compact and $\a$ is an embedding,
then $Y\cong X$. Proposition~\ref{p:E-aff+} characterizes the affine
compactifications for which the restriction $E(Q)\to E(Y)$ is an
isomorphism. We first consider compactifications arising from
Banach representations.
	Let
	$$
	(h,\a)\colon  (S,X) \rightrightarrows (\Theta(V)^{op}, V^*)
	$$
	be a weakly continuous representation %
	of a (not necessarily compact) $S$-system $X$ on a Banach space $V$.
It induces the $S$-compactification $X\to Y:=\overline{\a(X)}^{w^*}$
and the affine $S$-compactification
$X\to Q:=\overline{\operatorname{co}}^{w^*}\a(X)$.
	Since $h$ is weakly continuous it follows that the action of $S$ on
	the weak$^*$ compact unit ball $B^*$ (hence also on $Y$ and $Q$) is
	separately continuous.

By boundedness there is an $r>0$ with $Y\subseteq Q\subseteq rB^*$.
Identifying $B^*$ with $rB^*$ by scaling, we obtain the restriction
homomorphisms (Lemma~\ref{l:Env-all}(3))
\[
 \Psi\colon E(B^*)\to E(Q),\qquad \Phi\colon E(Q)\to E(Y).
\]

	\begin{lem} \label{l:algebras} \
		\ben
		\item
		$m(V, \overline{sp}^{norm}(A)) \subset \overline{sp}^{norm} (m(V,A))$ for every subset
		$A \subset V^*$. %
		\item The algebra of the compactification $S \to E(Y)$ is $\A(E(Y),e)=\lan m(V,Y) \ran$.
		\item The algebra of the compactification $S \to E(Q)$ is $\A(E(Q),e)=\lan m(V,Q) \ran$.
		\item The algebra of the compactification $S \to E(B^*)$ is
		$\A(E(B^*),e)= \lan m(V,V^*) \ran=A_h,$ where $A_h$ is the coefficient algebra.
		\een
	\end{lem}
	\begin{proof} (1) is straightforward. For other assertions
		use (1) and Lemma \ref{l:Env-all}(1) taking into account the definitions of Section \ref{s:p-univ}.
	\end{proof}

	\begin{defin} \label{d:E-compat}
		Let $X$ be an %
		$S$-space.
		\ben
		\item We say that an \emph{$S$-affine compactification} (Definition \ref{d:affinization}(2))
		$\a\colon  X \to Q$ is \emph{E-compatible} if the map
		$\Phi\colon  E(Q) \to E(Y)$ is an isomorphism
		(equivalently, is injective), where $Y:=\overline{\a(X)}$.
Equivalently, $\A(E(Q),e)\subseteq\A(E(Y),e)$. In the canonical
representation on $V=\mathrm{A}(Q)|_X$, Lemma~\ref{l:algebras}
expresses this as $m(V,Q)\subseteq\lan m(V,Y)\ran$.
		\item
		We say that a weakly continuous Banach representation $(h,\a)\colon  (S,X) \rightrightarrows
		(\Theta(V)^{op},V^*)$ of an
		$S$-space $X$ on a Banach space $V$ is:
		\begin{itemize}
			\item [(a)]
			$E$-\emph{compatible} if the map $\Phi\colon  E(Q) \to E(Y)$ is an isomorphism where
			$Q:= \overline{co} \ \a(X)$. %
			Equivalently, the induced affine compactification is E-compatible.
			\item [(b)]
			\emph{Strongly $E$-compatible} if the map $\Phi \circ \Psi\colon  E(B^*) \to E(Y)$ is an isomorphism.
			It is equivalent to saying that
			$m(V,V^*) \subset \lan m(V,Y) \ran$ (equivalently, $m(V,V^*) \subset \A(E(Y),e)$).
		\end{itemize}
		\een
	\end{defin}

	We say that $K \subset V^*$ is a $w^*$-\emph{generating} subset of $V^*$ if
	$sp(\overline{co}^{w^*}(K))$ is norm dense in $V^*$.
	A representation $(h,\a)$ of a system $(S,X)$ on $V$ is
	$w^*$-\emph{generating} (or simply \emph{generating})
	if $\a(X)$ is a $w^*$-generating subset of $V^*$.

	\begin{lem} \label{l:generating} \
		\ben
		\item
		For every space $X$ and
		a closed unital linear subspace $E \subset C(X)$ the regular
		$E$-representation $\a\colon  X \to E^*$ is generating.
		\item
		Let $E$ be a Banach space and let $\| \ \|_n, n \in \N$, be a sequence
		of norms on $E$ where each of the norms is equivalent to the given norm
		of $E$. For $v\in E,$ let
		$$
		N(v):=\left(\sum^\infty_{n=1} \| v \|^2_n\right)^{1/2} \hskip
		0.1cm \text{and} \hskip 0.1cm \hskip 0.1cm V: = \{ v \in E
		\bigm| N(v) < \infty \}.
		$$
		Denote by $j\colon  V \hookrightarrow E$ the inclusion map. Then
		$(V,N)$ is a Banach space, $j\colon  V \to E$ is a continuous linear
injection and $j^*(E^*)$ is norm dense in $V^*$. If $E=C(X)$ and
$\a=j^*\circ\delta\colon X\to V^*$ is the induced map,
		then $\a(X)$ is a $w^*$-generating subset of $V^*$.
		\een
	\end{lem}
	\begin{proof} (1)
		Indeed by Lemma \ref{l:state} every
		$\mu \in E^*$ is a finite linear combination of members of $M(E)=\overline{co}^{w^*} (\a(X))$.
Hence $\operatorname{sp}(\overline{\operatorname{co}}^{w^*}\a(X))=E^*$.

(2) Embed $V$ isometrically by $v\mapsto(v,v,\ldots)$ in the
$\ell_2$-sum of the spaces $(E,\|\cdot\|_n)$. The diagonal is closed,
since convergence in each coordinate implies convergence in the original
norm of $E$. The first coordinate gives continuity of $j$. By Hahn--Banach
every element of $V^*$ extends to the sum. Finite truncations of this
extension converge in the dual norm and restrict to elements of
$j^*(E^*)$ (cf.~\cite[Lemma~1.2.2]{Fa}). For $E=C(X)$ apply $j^*$
to the states in $M(C(X))$. They span $C(X)^*$ and their images
belong to $\overline{\operatorname{co}}^{w^*}\a(X)$ by weak$^*$
continuity of $j^*$ and Lemma~\ref{l:state}.
	\end{proof}

	\begin{lem} \label{norm-cl}  \
		\ben
		\item
		Suppose $\overline{co}^{w^*} (Y)=\overline{co}^{norm} (Y)$ holds for a weakly continuous representation $(h,\a)$ on a Banach space $V$,
		where $Y:=\overline{\a(X)}^{w^*}$.
		Then the representation is E-compatible.
		\item
		For $w^*$-generating representations, E-compatibility implies strong E-compatibility.
		\item
		For every regular representation
		of an $S$-space $X$ on a closed unital $S$-invariant linear subspace
		$V \subset \mathrm{WRUC}(X)$,
		E-compatibility implies strong E-compatibility.
		\item
		(Monotonicity)
Let $\a_i\colon X\to Q_i$ be $S$-affine compactifications of a compact
$S$-space $X$ with $\a_1\succeq\a_2$. If $\a_2$ is faithful, then
E-compatibility of $\a_1$ implies E-compatibility of $\a_2$.
		\een
	\end{lem}
\begin{proof}
(1) By Lemma~\ref{l:algebras}(1)--(2), $m(V,Q)$ is contained in the
closed linear span of $m(V,Y)$ and hence in $\A(E(Y),e)$.
Apply Definition~\ref{d:E-compat}.

(2) The elements of $E(B^*)$ extend to linear contractions on $V^*$
by Lemma~\ref{l:W=E}(1) and its proof. Two such operators agreeing on
$Q$ agree on its norm-dense linear span, so $\Psi$ is injective.

		(3) Use (2) and Lemma \ref{l:generating}(1).

(4) Since $\a_2$ factors through $\a_1$, faithfulness of $\a_2$ implies
that of $\a_1$. Identifying both copies of $X$, we have onto maps
$E(Q_1)\to E(Q_2)\to E(X)$. The composite is injective, hence so
is the second map.
	\end{proof}

Faithfulness of the smaller compactification in (4) is essential.
Take a non-injective point-transitive cascade $Y$
(Example~\ref{t:Z-intro-generated} below). The orbit map gives a factor
$\beta\Z\to Y$. The E-compatible compactification
$\beta\Z\hookrightarrow P(\beta\Z)$ dominates
$\beta\Z\to Y\hookrightarrow P(Y)$ by pushforward of measures.
The latter fails E-compatibility since $Y$ is non-injective.
Here $\beta\Z$ is injective by Theorem~\ref{t:introv<->inj}
applied to $l_\infty(\Z)$.

	\begin{lem} \label{l:E-compatible}
		Let $X$ be an $S$-space and
		$(h,\a)\colon  (S,X) \rightrightarrows (\Theta(V)^{op},V^*)$ a weakly continuous
		representation of $(S,X)$ on a Banach space $V$.
		Let $j\colon  S \to E(Y)$ be the Ellis compactification for the $S$-system $Y:=\overline{\a(X)}$.
Put $j_h(s)=h(s)^*|_{B^*}$. TFAE
		\ben
		\item
		The representation $(h,\a)$ is strongly E-compatible.%
		\item
There exists a $j(S)$-admissible embedding $h'\colon E(Y)\hookrightarrow\E(V)$ such that $h'\circ j=j_h$.
		\item
The semigroup compactifications $j\colon S\to E(Y)$ and
$j_h\colon S\to\overline{j_h(S)}\subseteq\E(V)$ are equivalent.
		\item
		$m(V,V^*) \subset \lan m(V,Y) \ran$ (equivalently, $m(V,V^*) \subset \A(E(Y),e)$).
		\een
	\end{lem}
	\begin{proof}
By Lemma~\ref{l:W=E}, the Ellis compactification of the dual ball
identifies with $j_h$ and its inclusion in $\E(V)$ is admissible.
This gives the equivalence of (1), (2) and (3).

		(1) $\Leftrightarrow$ (4): Use Lemma \ref{l:algebras}.
	\end{proof}

	\begin{prop} \label{p:E-aff+}
		TFAE
		\ben
		\item
		An affine $S$-compactification $\a\colon  X \to Q$ of an $S$-space $X$ is
		E-compatible.
		\item
		The induced representation of $(S,X)$ on the Banach space
		$V:= A(Q)|_X \subset \mathrm{WRUC}(X)$, the affine compactification space of
		$\a$, is E-compatible (equivalently, strongly E-compatible).
		\item
		$m(V,V^*) \subset \lan m(V,Y) \ran$, (equivalently,  $m(V,M(V)) \subset \lan m(V,Y) \ran$), where $Y:=\overline{\a(X)}$.
		\item
		For every $f \in V$ we have
		$$
		\overline{co (X_f)}^p \subset \lan m(V, Y) \ran.
		$$
		\een
	\end{prop}
	\begin{proof}
		(1) $\Leftrightarrow$ (2)
		By Definition \ref{d:E-compat} and the description of affine compactifications (Lemma \ref{aff-descr})
		taking into account Lemma \ref{norm-cl}(3).

		(2) $\Leftrightarrow$ (3):
		Use Lemma \ref{l:E-compatible} (taking into account that by Lemma \ref{l:state}(3)
		every $\mu \in V^*$ is a finite linear combination of members of $M(V)$).

		(3) $\Leftrightarrow$ (4): Clearly, $m(V,M(V))=\bigcup_{f \in V} m(f,M(V)).$
		Recall that, by Lemma \ref{l:prop}, for each $f \in V$ we have
		$\overline{co (X_f)}^p=m(f,M(V)).$
	\end{proof}

For a semigroup without identity the functions in
$\overline{\operatorname{co}}^p(X_f)$ have domain $S^1$.
In (4) take their restrictions to $S$ (Lemma~\ref{l:prop}).

	\subsection{Affine semigroup compactifications}

	The second assertion of the next result shows that every affine semigroup compactification is E-compatible. %

	\begin{prop} \label{p:dominates}
		Let $\nu\colon  S \to Q$ be an affine semigroup compactification
		and let $P = \overline{\nu(S)}$.
		Then
		\ben
		\item \cite[p. 123]{BJM}
		The space $V=\mathrm{A}(Q)|_S$
		is introverted.
		\item
		The affine compactification $\nu\colon  S \to Q$ is E-compatible,
		that is, the restriction map $E(Q) \to E(P)=P$ is an isomorphism.
		\een
	\end{prop}
	\begin{proof}
(1) Apply Fact~\ref{f:adm}(2).

(2) The element $\nu(e)$ is a two-sided identity on $Q$. Indeed,
both translations by $\nu(e)$ are continuous and affine and fix
$\nu(S)$ pointwise. Right continuity makes $p\mapsto L_p$, $L_p(q)=pq$,
a continuous map from $P$ onto $E(Q)$, and evaluation at $\nu(e)$
is its inverse. The same description holds on $P$. Thus restriction
$E(Q)\to E(P)$ is an isomorphism.
	\end{proof}

	\begin{defin} \label{d:intro-gen}
		We say that a
		subalgebra
		$\A \subset C(S)$ is \emph{intro-generated} %
		if there exists an introverted subspace $V \subset \A$ such that
		$\langle V \rangle=\A$.
	\end{defin}

\begin{remark} \label{r:J-intro}
For a closed unital left translation invariant subalgebra $\A$ of
$C(S)$ put
\[
 J(\A)=\{f\in\A:\overline{\operatorname{co}}^{\,p}(Sf)\subseteq\A\},
 \qquad Sf=\{s\mapsto f(su):u\in S\},
\]
where the closure is taken in $\R^S$. Then $J(\A)$ is the largest
introverted subspace of $\A$. In particular, $\A$ is intro-generated
iff $\A=\langle J(\A)\rangle$, and introverted iff $\A=J(\A)$.

Indeed, work on $B=l_\infty(S)=C(S_d)$ and put
$D_\lambda f(s)=\lambda(u\mapsto f(su))$ for $\lambda\in B^*$.
As $\lambda$ runs over $M(B)$ we obtain precisely
$\overline{\operatorname{co}}^{\,p}(Sf)$ by Lemma~\ref{l:state}(2).
By (3) of the same lemma, $f\in\A$ belongs to $J(\A)$ iff
$D_\lambda f\in\A$ for every $\lambda\in B^*$. These operators are
bounded, commute with left translations and satisfy
$D_\mu D_\lambda=D_{\mu\odot\lambda}$ by Fact~\ref{f:product}(1).
Thus $J(\A)$ is closed, unital, left translation invariant and
invariant under all $D_\lambda$. By Hahn--Banach it is introverted.
Conversely, restricting $\lambda$ to any introverted subspace of $\A$
shows that this subspace lies in $J(\A)$. For $\A=\UC(G)$ see
Theorem~\ref{t:adj-coeff} below.
\end{remark}

	Below, in Theorem \ref{e:dist-not}, we show that the m-introverted algebra
of all distal functions $\mathrm{D}(\Z)$ is not intro-generated.
Example~5.12 of \cite{GM-AffComp13} (arXiv version) gives an intro-generated
m-introverted subalgebra of $l_\infty(\Z^2)$ which is not introverted.
Example~\ref{t:Z-intro-generated} gives such an algebra on $\Z$.

	\begin{thm} \label{t:conditions-new} (When a semigroup compactification is an operator compactification)

Let $\nu\colon S\to P$ be a right topological semigroup compactification
of a semitopological semigroup, possibly without identity, and let
$\A=\nu^*C(P)$ be its m-introverted algebra.
		TFAE
		\ben
		\item
		The compactification $\nu\colon S \to P$ is equivalent to a standard operator
		compactification on a Banach space.
		\item
		The compactification $\nu\colon S \to P$ is equivalent to an operator
		compactification on a locally convex vector space.
		\item
		There exists an affine (equivalently, \emph{standard affine}) semigroup compactification $\psi\colon  S \to Q$
		such that
		the compactification $\psi \colon  S \to  \overline{\psi(S)}$ is equivalent to
		$\nu\colon S \to P$.
		\item
		The algebra $\A$
		of the compactification $\nu\colon S \to P$ is intro-generated.
		\item
There exists a closed unital $S$-subspace $V\subseteq\mathrm{WRUC}(S)$
with $\langle V\rangle=\A$ and
$\overline{\operatorname{co}}^{\,p}(Sf)\subseteq\A$ for every $f\in V$.

		\een
	\end{thm}
	\begin{proof}
(1) implies (2). For (2) $\Rightarrow$ (3) take the closed convex
hull of the operator compactification (Remark~\ref{r:affAnd}(3) and
Proposition~\ref{l:W=Univ}(2)). For (3) $\Rightarrow$ (4) take
$V=\psi^*\mathrm{A}(Q)$ and apply Fact~\ref{f:adm}(2) and
Remark~\ref{r:affAnd}(1).

(4) $\Leftrightarrow$ (5). By Remark~\ref{r:J-intro} we can take
$V=J(\A)$ in (5), since $J(\A)\subseteq\mathrm{WRUC}(S)$ by
Remark~\ref{r:introInWRUC}. Conversely, every $V$ as in (5) is
contained in $J(\A)$.

(4) $\Rightarrow$ (3). Take the affine semigroup compactification
associated to $J(\A)$ by Fact~\ref{f:adm}(2). By Remark~\ref{r:affAnd}(1)
the closure of the image of $S$ has algebra $\langle J(\A)\rangle=\A$,
so it gives the required compactification.

(3) $\Rightarrow$ (1). By Proposition~\ref{l:W=Univ}(2) we may take
$\psi$ standard. Then $\psi\colon S\to\overline{\psi(S)}$ is a standard operator compactification.
	\end{proof}

	\subsection{Injectivity of compact dynamical systems}
	\label{s:inj}

The WRUC hypothesis in the following definition ensures separate
continuity of the action on $P(X)$ (Proposition~\ref{bar}(2)).
It holds for every jointly continuous compact system
(Lemma~\ref{l:classes}(2)).

	\begin{defin} \label{d:inj}
		We say that a compact WRUC $S$-system $X$ is \emph{injective} if one
		(hence all) of the following equivalent conditions
		are
		satisfied:

		\ben
		\item The greatest affine $S$-compactification $X \to P(X)$ is E-compatible.
		\item
		The regular representation of $(S,X)$ on the Banach space $C(X)$ is (strongly) E-compatible.
		\item
$m(C(X),C(X)^*)\subseteq\lan m(C(X),X)\ran=j_X^*C(E(X))$,
where $j_X\colon S\to E(X)$ is the Ellis compactification.
For a monoid this algebra is $\A(E(X),e)$.
		\item Every faithful affine $S$-compactification $X \hookrightarrow Q$ is E-compatible.
		\een
	\end{defin}
\begin{proof}
The regular representation on $C(X)$ induces $X\hookrightarrow P(X)$,
so Proposition~\ref{p:E-aff+} gives (1)--(3) as equivalent conditions.
Since $X\hookrightarrow P(X)$ is the greatest faithful affine
$S$-compactification, (1) implies (4) by Lemma~\ref{norm-cl}(4),
and (4) includes (1).
	\end{proof}

	\begin{prop} \label{p:from-inj}
		Let $X$ be an injective %
		$S$-system.
		Then the enveloping semigroup compactification $S \to E(X)$
		is equivalent to a (standard) operator compactification and hence
		all of the equivalent conditions of Theorem \ref{t:conditions-new} are satisfied.
	\end{prop}
	\begin{proof} Since $X$ is injective the regular representation of $(S,X)$ on $C(X)$ is weakly continuous and E-compatible.
		Now apply Lemma \ref{l:E-compatible}. %
	\end{proof}

	\begin{thm} \label{t:introv<->inj}
Let $\a\colon S\to P$ be a semigroup compactification of a semitopological
monoid $S$. Then the $S$-system $P$ is injective iff the algebra
$V=\a^*C(P)$ is introverted.
\end{thm}
\begin{proof}
Identify $C(P)$ with $V$ via $\a^*$. By Fact~\ref{f:adm}(1), $V$ is
m-introverted, so $m(C(P),P)\subseteq V$. If $P$ is injective,
Definition~\ref{d:inj}(3) gives $m(V,V^*)\subseteq V$, i.e., $V$ is
introverted. This implication holds even without an identity.

Conversely, let $V$ be introverted. Then $P$ is WRUC-compatible
since all the coefficients in $m(V,V^*)$ are continuous.
Now $m(F,\a(e))=\a^*F$ for every $F\in C(P)$, so $m(C(P),P)=V$.
The same criterion gives injectivity.
	\end{proof}

\begin{example} \label{t:Z-intro-generated} \AIproofmark[OpenAI Codex]
There are two introverted closed unital translation-invariant subalgebras
$B_1,B_2\subseteq l_\infty(\Z)$ whose generated closed algebra
$\A=\langle B_1\cup B_2\rangle$ is m-introverted and intro-generated
but fails to be introverted. The point-transitive cascade $Y=MM(\A)$
is non-injective and admits a faithful E-compatible affine compactification.
This answers Problem~5.13 of \cite{GM-AffComp13} (arXiv version).

Two injective compact metrizable affine $\Z$-systems can have a
non-injective product. Moreover, there is an injective compact metrizable
cascade $Z$ such that both $Z^2$ and $E(Z)$ are non-injective.
\end{example}
\begin{proof}
Let $I=\{0,1,\ldots\}$ and put $a_i=10^{3i}$, $b_j=10^{3j+1}$
and $c_k=10^{3k+2}$ for $i,j,k\in I$. For $h\in l_\infty(\Z)$ put
\[
 p_b(h)=\sup_{t\in\Z}\sum_{j\ge0}\sup_{i\ge0}
 |h(t+a_i+b_{j+1})-h(t+a_i+b_j)|.
\]
Define $p_a$ by interchanging $(a_i)$ and $(b_j)$, and let $B_1,B_2$
be the uniform closures of the spaces where $p_b,p_a$, respectively,
are finite. These are unital translation-invariant algebras since
$p_b(hg)\le\|h\|_\infty p_b(g)+\|g\|_\infty p_b(h)$ and likewise for $p_a$.

Write $D_\lambda h(n)=\lambda(u\mapsto h(n+u))$ for
$\lambda\in l_\infty(\Z)^*$. Then $p_b(D_\lambda h)\le\|\lambda\|p_b(h)$.
Indeed, fix $t$, a finite list $i_0,\ldots,i_N$ and signs $\varepsilon_j$.
The function of $u$ given by
\[
 \sum_{j=0}^N\varepsilon_j
 \big[h(t+u+a_{i_j}+b_{j+1})-h(t+u+a_{i_j}+b_j)\big]
\]
has supremum norm at most $p_b(h)$. Apply $\lambda$, then take the
supremum over the signs, indices, $N$ and $t$. The estimate for $p_a$
is the same. Since $\|D_\lambda\|\le\|\lambda\|$, both $B_i$ and
$V=\overline{B_1+B_2}^{\|\cdot\|}$ are invariant under every $D_\lambda$,
hence introverted by Hahn--Banach. Thus $\A=\langle V\rangle$ is
intro-generated. For $\chi\in MM(\A)$ the operator $D_\chi$ on
functions in $\A$ is multiplicative and sends $V$ into $V$ (extend
$\chi$ linearly by Hahn--Banach). By uniform approximation $D_\chi\A\subseteq\A$.

For $h\in\A$ the columns $v_j=(h(a_i+b_j))_{i\in I}$ form a relatively
norm compact set in $l_\infty(I)$. Indeed, this property defines a
uniformly closed algebra by total boundedness. If $p_b(h)<\infty$ then
$\sum_j\|v_{j+1}-v_j\|_\infty\le p_b(h)$, so the columns converge in norm.
If $p_a(h)<\infty$ the rows converge in norm. Replacing their tail by
its limit approximates the columns uniformly by a bounded set in a
finite-dimensional subspace.

Put $r_i(k)=(-1)^{\lfloor k/2^i\rfloor}$ and define
$(f,g)(a_i+b_j+c_k)=(r_i(k),r_j(k))$, with $f=g=0$ elsewhere.
Finite signed decimal expansions with digits $0,\pm1$ are unique, since
in a difference of two expansions the largest nonzero term dominates
all lower terms. Fix $t$. A nonzero entry of $f(t+a_i+b_j)$ requires
$t=a_{i'}-a_i+b_{j'}-b_j+c_k$. If the $b$-terms cancel in one such
expansion, they cancel in all of them. In that case the same $i',k$
work for that row at every $j$, so the columns agree. Otherwise the
negative $b$-term fixes $j$, and at most one column is nonzero.
Consequently $p_b(f)\le2$ and, by symmetry, $p_a(g)\le2$.

Let $\varphi$ be a weak$^*$ cluster point of the states
$2^{-N}\sum_{k<2^N}\delta_{c_k}$ on $\A$. For $N>\max(i,j)$ the
dyadic average of $r_i(k)r_j(k)$ is $\delta_{ij}$, by counting the
$i$th and $j$th binary digits. Thus $D_\varphi(fg)(a_i+b_j)=\delta_{ij}$.
The columns are pairwise at distance one, so $fg\in\A$ but
$D_\varphi(fg)\notin\A$.

By Theorem~\ref{t:introv<->inj}, $Y$ is non-injective.
By Theorem~\ref{t:conditions-new} and Proposition~\ref{p:dominates}(2),
$\Z\to Y$ is induced by an affine semigroup compactification
$\Z\to Q$ with $Y\hookrightarrow Q$ faithful and E-compatible.

For the shift $(Th)(t)=h(t+1)$ on $[-1,1]^\Z$ put $K_b=\{h:p_b(h)\le2\}$
and $K_a=\{h:p_a(h)\le2\}$. These are compact metrizable convex systems
since the bounds are shift invariant and given by closed inequalities
on finite sets of coordinates. By Lemma~\ref{l:Env-all}(1),
$j_{K_b}^*C(E(K_b))=B_1$. Indeed, the coordinate functions separate
points and yield all translates of members of $K_b$ as coefficients.
Every bounded $h$ with $p_b(h)<\infty$ is a scalar multiple of such a member.

For a polynomial $F$ in the coordinates, the product estimate gives
$p_b(m(F,h))\le C_F$ uniformly on $K_b$. Integrating the finite signed
sums above gives $p_b(m(F,\mu))\le C_F$ for $\mu\in P(K_b)$. Thus
$m(C(K_b),C(K_b)^*)\subseteq B_1$ by Stone--Weierstrass and linearity.
By Definition~\ref{d:inj}(3), $K_b$ is injective. Similarly for $K_a$ and $B_2$.

Put $W=K_b\times K_a$ and $Z=K_b\sqcup K_a$. By Lemma~\ref{l:Env-all}(1)
the Ellis compactifications of $W,Z$ and $Z^2$ all have algebra $\A$.
Hence $E(W)\cong E(Z)\cong E(Z^2)\cong Y$, necessarily nonmetrizable
since $\A$ is nonseparable by Theorem~\ref{m-intro to intro}.
Splitting measures over the components gives
$m(C(Z),C(Z)^*)\subseteq B_1+B_2$, so $Z$ is injective.

Since $(f,g)\in W$, push $\varphi\in P(Y)$ forward under $p\mapsto p(f,g)$
to $\eta\in P(W)$. For $F(x,y)=x(0)y(0)$ we get
$m(F,\eta)(n)=\varphi(u\mapsto f(n+u)g(n+u))=D_\varphi(fg)(n)$.
This coefficient lies outside $\A$ and is unchanged if we extend $F$
by zero off the clopen component $W$ of $Z^2$. Thus both $W$ and $Z^2$
fail to be injective.
\end{proof}

	\begin{lem} \label{l:E -> X}
		Let $X$ be a compact
		point-transitive
		$S$-system.
		If the enveloping semigroup $E(X)$,
		as an $S$-space, is injective then $X$ is also injective.
	\end{lem}
	\begin{proof}
Choose a transitive point $z$. The onto $S$-map $q\colon E(X)\to X$,
$p\mapsto pz$, makes $X$ WRUC-compatible: $q^*$ is an equivariant
isometry and functionals extend by Hahn--Banach. For $f\in C(X)$
and $\mu\in C(X)^*$ lift $\mu$ along $q$ to $\tilde\mu\in C(E(X))^*$.
Then $m(f,\mu)=m(f\circ q,\tilde\mu)$ belongs to the algebra of
$S\to E(E(X))$ by injectivity. This is the algebra of $S\to E(X)$
by Lemma~\ref{l:Env-all}(4). Apply Definition~\ref{d:inj}(3).
	\end{proof}

\begin{exer} \label{ex:disk-injectivity}
On the closed unit disk $D\subseteq\C$ consider the homeomorphism
$Tz=z\exp(2\pi i|z|)$ (see \cite[Remark~5.10 and Example~10.7]{GM-hns06}).
Show that $E(D)$, as a cascade, is injective but $D$ is not.
Thus point transitivity in Lemma~\ref{l:E -> X} is essential.
\end{exer}

\phantomsection\label{r:inj-ex}
\textbf{Some examples of injective dynamical systems}
\sk

	Let $G$ be a topological group.
	As in Remark \ref{r:univ} a property $\Pcal$ of continuous compact
	$G$-systems is said to be {\it suppable} if it is preserved
	by the operations of taking products and subsystems.
	To every suppable property $\Pcal$ corresponds a universal point-transitive $G$-system
	$(G,G^\Pcal)$ (see e.g. \cite[Proposition 2.9]{GM-hns06}).

	\begin{remark} \label{r:injEx} \
		\ben
		\item
		Suppose $\mathcal{P}$ is a suppable property of dynamical systems
		such that whenever $(G,X)$ has $\mathcal{P}$ then so does $(G,P(X))$.
Then $Y=G^\Pcal$ is injective. Indeed, $E(P(Y))$ has $\Pcal$
as a subsystem of a power of $P(Y)$. For the distinguished transitive
point $y\in Y$, universality, restriction and evaluation give onto maps
$Y\to E(P(Y))\to E(Y)\to Y$ taking $y$ to the two identities and
back to $y$. Their composite fixes the dense orbit $Gy$, so all three
maps are isomorphisms.
		This way we see that, for example,
		the universal point-transitive (i) equicontinuous, (ii) WAP, (iii) HNS and (iv) tame dynamical systems, are all injective.

\item Every point-transitive jointly continuous compact $G$-system
is a factor of the injective system $G^{\mathrm{RUC}}$ (see (1)).
Example~\ref{t:Z-intro-generated} therefore also gives a factor
of an injective cascade which fails to be injective.

		\item
		Every tame $S$-system is injective (Theorem \ref{t:tame is inj}).
For a single continuous self-map of a compact metric space see
K\"ohler \cite[Theorem~5.3]{Ko}. Glasner's proof for metrizable tame
group systems uses the Fr\'echet property of $E(X)$
\cite[Theorem~1.5]{Gl-tame}.

		\een
	\end{remark}

\begin{prop} \label{p:inj-inverse-limit}
An inverse limit of injective compact $S$-systems with surjective
bonding maps is injective.
\end{prop}
\begin{proof}
Let $X=\varprojlim X_i$, with projections $\pi_i$. The union of
the pullbacks $\pi_i^*C(X_i)$ is a uniformly dense subalgebra of
$C(X)$ by Stone--Weierstrass. For $f=f_i\circ\pi_i$ and
$\mu\in C(X)^*$ we have $m(f,\mu)=m(f_i,(\pi_i)_*\mu)$.
By injectivity of $X_i$ this belongs to $\A(E(X_i),e)\subseteq
\A(E(X),e)$, since $\pi_i$ is onto. Pass to uniform limits using
$\|m(f,\mu)\|_\infty\le\|f\|_\infty\|\mu\|$. Continuity of these
coefficients gives WRUC-compatibility and Definition~\ref{d:inj}(3)
gives injectivity.
\end{proof}

Surjectivity matters here. Let $X$ be a non-injective cascade and
take the decreasing systems $X_n=X\times[0,1/n]^\Z$ ($n\ge1$),
with the shift on the second coordinate and the inclusions as bonding
maps. Their limit is a copy of $X$. Each $X_n$ has a factor containing
a full two-shift, whose Ellis semigroup is $\beta\Z$ since the values at
coordinate zero along a binary sequence distinguish the ultrafilters.
Thus $\beta\Z\to E(X_n)$ is an isomorphism, and so is
$E(P(X_n))\to E(X_n)$ since it too is a factorization of this map.

	\begin{remark} \label{r:intro} \
		\ben
		\item Theorem \ref{t:introv<->inj} shows that injectivity can serve as a key property
		in providing introverted subalgebras of $C(S)$.
		In particular, the algebras in Remark \ref{r:injEx}(1) are introverted.

Every closed unital subspace $V\subseteq\mathrm{WAP}(S)$ invariant
under both left and right translations is introverted
(cf.~\cite[Ch.~III, Lemma~8.8]{BJMo}). Indeed, for $f\in V$ the
orbit $Sf$ is relatively weakly compact by symmetry of the DLP for $f(st)$.
Its closed convex hull is weakly compact, hence pointwise closed,
and lies in $V$. It contains $m(f,M(V))$ by Lemma~\ref{l:prop}.
This applies to $\AP(S)$ and, for topological groups, to $\Hilb(G)$.
Left invariance alone fails even for
$S=S_3$. For a nonnormal subgroup $H$, the functions constant on
the cosets $xH$ form a left invariant subspace, but
$m(\mathbf1_H,\delta_t)(x)=\mathbf1_H(xt)$ need not belong to it.
		It is also well known that  %
		$\mathrm{RUC}(S)$ is an introverted algebra (see \cite[p. 163]{BJM}).
		Hence, the corresponding semigroup
		compactifications, the greatest ambit $S \to S^\mathrm{{RUC}}$, the Bohr compactification $S \to S^\mathrm{{AP}}$ and the
		universal semitopological semigroup compactification $S \to S^\mathrm{{WAP}}$, respectively,
		are operator compactifications (Theorem \ref{t:conditions-new})
		and can be extended to affine semigroup compactifications.%

		\item
By Theorem~\ref{m-intro to intro}, every m-introverted Banach
$S$-subalgebra of $\Tame_{s.c}(S)$, hence also of $\Asp_{s.c}(S)$
or $\mathrm{WAP}(S)$, is introverted.
		\item
		The Roelcke algebra
		$\mathrm{UC}(G)=\mathrm{LUC}(G) \cap \mathrm{RUC}(G)$
can fail to be m-introverted even for a Polish group $G$, as shown
by the homeomorphism group of the Cantor set
\cite[Theorem~13.4 and Remark~13.7]{GM-NewAlg08}.
		\een
	\end{remark}

	\textbf{Examples of non-injective systems}
	\sk

In the following group results $G$ may be semitopological and the
actions separately continuous. In applying criteria for minimality,
distality and equicontinuity we may give the acting group the discrete
topology: these properties depend only on its family of transformations.
	Let $Q$ be an affine compact $G$-system and let $ext\ Q$ denote the set
	of extreme points of $Q$. The system $Q$ is said to be \emph{minimally generated} \cite{Gl-af} if
	the $G$-subsystem $\overline{ext \ Q}$ is minimal.
	We recall the following theorem of E. Glasner.

	\begin{fact} \label{t:Glasner}
		(Glasner \cite[Theorem 1.1]{Gl-af})
		Let $Q$ be a minimally generated metric distal affine compact $G$-system. Then $Q$ is  equicontinuous.
	\end{fact}

	\begin{lem} \label{l:min-gen}
		Let $Q$ be a compact convex set with a separately continuous affine
		action of $G$ and let $X$ be a minimal closed $G$-invariant subset of $Q$.
		TFAE
		\ben
		\item $X=\overline{ext \ Q}$.
		\item $\overline{co} (X) = Q$.
		\een
	\end{lem}
	\begin{proof}
		(1) $\Rightarrow$ (2):   By Krein-Milman theorem (see for example %
		\cite[p. 659]{Vr-bookDS93}), $Q=\overline{co} (ext \ Q)$.
		Hence, we get $Q=\overline{co} (\overline{ext \ Q})=\overline{co} X$.

(2) $\Rightarrow$ (1). By Milman's theorem \cite[p.~659]{Vr-bookDS93},
$ext\ Q\subseteq X$. Choose $z\in ext\ Q$ by Krein--Milman. Each $gz$
is extreme since $g$ is an affine homeomorphism, and $Gz$ is dense in
$X$ by minimality. Thus $X=\overline{ext\ Q}$.
	\end{proof}

	\begin{remark} \label{r:Glasnerthm}
Fact~\ref{t:Glasner} holds for arbitrary compact $Q$. Penazzi
\cite[Theorem~1]{Pen} proves the nonmetrizable result for strongly
distal minimal systems, where $P(X)$ is distal. For a general minimally
generated affine system the following reduction suffices.

Put $X=\overline{ext\ Q}$. If $Q$ is not equicontinuous, choose
$f\in\mathrm{A}(Q)$ and $g_n\in G$ such that the $fg_n$ are uniformly
separated in supremum norm. Indeed, continuous affine functions
determine the uniformity of $Q$, and Arzel\`a--Ascoli applies to each
bounded orbit. Starting with $H_0=\langle g_n:n\ge1\rangle$ and
$F_0=\{f\}$, construct an increasing sequence of countable subgroups
$H_n$ and countable families $F_n\subseteq\mathrm{A}(Q)$. For every
nonempty basic open set in $X$ given by finitely many members of $F_n$
and rational intervals, finitely many $G$-translates cover $X$ by
minimality. Adjoin all these translating elements to $H_n$ to generate
$H_{n+1}$, and put $F_{n+1}=F_n H_{n+1}$. Then $F=\bigcup_n F_n$
is invariant under $H=\bigcup_n H_n$.

Evaluation on $F$ gives a metrizable affine $H$-factor $\pi\colon
Q\to Q_0$, with $H$ regarded as discrete. Every $H$-orbit in
$\pi(X)$ meets every nonempty basic open set by the finite covers
above. Thus $\pi(X)$ is minimal and affinely generates $Q_0$, so
$Q_0$ is minimally generated by Lemma~\ref{l:min-gen}. It is distal
as a factor of the distal $H$-system $Q$ (its Ellis semigroup is a
homomorphic image of a group). Fact~\ref{t:Glasner} gives
equicontinuity on $Q_0$. But $f$ descends to $Q_0$ and the $g_n$
belong to $H$, so its orbit there still contains the uniformly
separated sequence, a contradiction.
	\end{remark}

	\begin{prop} \label{p:not-E-fl}
		Let $X$ be a compact distal minimal $G$-system with separately continuous action.
		TFAE
		\ben
		\item
		$X$ admits an E-compatible faithful affine compactification $\a\colon  X \hookrightarrow Q$.
		\item
The system $(G,X)$ admits a proper weakly continuous E-compatible
representation $(h,\a)$ on a Banach space, i.e., $\a$ is an embedding.
		\item
		$X$ is equicontinuous.
		\item
		$X$ is injective.
		\een
	\end{prop}
	\begin{proof}
		(1) $\Leftrightarrow$ (2) Follows directly from Proposition \ref{p:E-aff+} and Definition \ref{d:E-compat}.

		(1) $\Rightarrow$ (3). Since $X$ is distal, $E(X)$ is a group by Ellis' theorem.
		By (1), $E(Q)\to E(X)$ is an isomorphism. Thus $E(Q)$ is a group
		and $Q$ is distal. By Fact~\ref{t:Glasner}, Lemma~\ref{l:min-gen}
		and Remark~\ref{r:Glasnerthm}, $Q$ and hence $X$ are equicontinuous.

(3) $\Rightarrow$ (4). The compact topological group $E(X)$ acts
jointly continuously on $X$, hence also on $P(X)$ by pushforward.
Since $G\to E(X)$ is continuous with dense image, restriction
$E(P(X))\to E(X)$ is inverse to this pushforward representation.
In particular $X$ is WRUC-compatible and injective.

		(4) $\Rightarrow$ (1) Apply Definition \ref{d:inj}.
	\end{proof}

	\begin{thm} \label{p:not-E-gr}
		Let $P$ be a compact right topological \underline{group} and let
		$\nu\colon  G \to P$ be a right topological semigroup compactification of a group $G$.
		TFAE
		\ben
		\item
		The compactification $\nu\colon  G \to P$ %
		is equivalent to an operator compactification.
		\item There exists a $\nu(G)$-admissible embedding of $P$ into
		$\E(V)$ for some Banach space $V$.
		\item
		$P$ is a topological group. \een
	\end{thm}

\begin{proof}
(3) $\Rightarrow$ (1). The regular co-representation of the compact
group $P$ on $C(P)$ is strongly continuous. Its adjoints distinguish
the points of $P$ by evaluation at $\delta_e$. Restrict along $\nu$.

(1) $\Rightarrow$ (2). Apply Theorem~\ref{t:conditions-new} and
Lemma~\ref{l:W=E}(3).

For (2) $\Rightarrow$ (3) we show that \emph{any} admissible
embedding of a compact right topological group $P$ into $\E(V)$ makes
$P$ a topological group. Identify $P$ with its image, write $u$
for its identity and take a dense subsemigroup
$D\subseteq\Lambda(P)$ witnessing admissibility. On
$Q=\overline{\operatorname{co}}(P)\subseteq\E(V)$, left multiplication
by $d\in D$ is continuous and affine. It maps $Q$ onto $Q$ because
$dP=P$. In particular $u$ acts identically on $Q$, since $ud=d$.
For each $q\in Q$, right continuity and density of $D$ give $Pq\subseteq Q$.
Thus $L_{d^{-1}}$ is the inverse of $L_d$ on $Q$ and is continuous
there by compactness.

The subgroup $H$ generated by $D$, with the discrete topology, acts on
$Q$ by affine homeomorphisms. The map $p\mapsto L_p|_Q$ identifies
$P$ with $E(H,Q)$ by right continuity, density of $H$ and evaluation
at $u$. Hence $Q$ is distal. Each right translation by $p\in P$
is a homeomorphism of $P$, so $Hp$ is dense and $P$ is a minimal
$H$-subsystem. As $P$ affinely generates $Q$,
Lemma~\ref{l:min-gen} and Remark~\ref{r:Glasnerthm} give
equicontinuity of $Q$. Its Ellis group $P$ is therefore topological.
\end{proof}

	Let $\mathrm{D}(\Z)$ be the algebra of all distal functions on $\Z$ and $\Z \to
	\Z^{\mathrm{D}(\Z)}$ the corresponding semigroup compactification (see \cite[p. 178]{BJM}).
The distal ambit has a minimal distal non-equicontinuous cascade as
a factor (see \cite[p.~288]{Gl-tame}), so its right topological group
cannot be topological. Proposition~\ref{p:not-E-fl} and
Theorems~\ref{t:conditions-new} and~\ref{p:not-E-gr} now give the
following assertions, with (4) using the stronger implication just proved.

	\begin{thm}  \label{e:dist-not} \
		\ben
		\item
		The semigroup compactification $\Z \to \Z^{\mathrm{D}(\Z)}$ is not an operator compactification.
		\item
		The algebra of all distal functions $\mathrm{D}(\Z)$ is not
		intro-generated.
		\item
		$(\Z,\Z^{\mathrm{D}(\Z)})$ is a minimal %
		distal cascade which
		does not admit faithful E-compatible affine compactifications.
		\item
The compact right topological group $\Z^{\mathrm{D}(\Z)}$ admits
no admissible embedding into $\E(V)$ for any Banach space $V$.
		\een
	\end{thm}

\begin{thm} \label{t:rt-semigroup-embedding}
Every compact Hausdorff right topological semigroup $P$ admits a
topological semigroup embedding into $\E(C(P^1))$.
\end{thm}
We will use the following description of $\E(C(K))$.

\begin{prop} \label{p:CK-adjoint-density}
For every compact Hausdorff space $K$ we have
$\E(C(K))=\Theta(C(K)^*)$, with the
weak$^*$ operator topology on $\Theta(C(K)^*)$. Every linear contraction
$T$ on $C(K)^*$ is a strong operator limit of adjoints $A^*$ of
finite-rank contractions $A$ on $C(K)$. If $T$ is positive and
maps $P(K)$ into itself, the approximating operators $A$ can be
chosen positive and unital.
\end{prop}
\begin{proof}
Fix finitely many signed Radon measures $\mu_i$ on $K$ and
$\varepsilon>0$. Put $\lambda=\sum_i|\mu_i|$. We may assume
$\lambda\ne0$. Write $\mu_i=h_i\lambda$ and choose $g_i\in C(K)$
with $\|h_i-g_i\|_{L_1(\lambda)}<\varepsilon$. Take a finite continuous
partition of unity $(u_j)$ such that each $g_i$ has oscillation
less than $\varepsilon$ on each $\operatorname{supp}u_j$.
Put $\nu_j=u_j\lambda/\lambda(u_j)$ if $\lambda(u_j)>0$ and take
any $\nu_j\in P(K)$ otherwise. Define
\[
 R\mu=\sum_j\mu(u_j)\nu_j,\qquad
 Af=\sum_j\langle f,T\nu_j\rangle u_j.
\]
Both operators are finite-rank contractions since
$\sum_j|\mu(u_j)|\le\|\mu\|$ and $\|T\nu_j\|\le1$.
Clearly $A^*=TR$, and $A$ is positive and unital if $T\nu_j\in P(K)$
for every $j$.

Now $R(g_i\lambda)=(\sum_j\nu_j(g_i)u_j)\lambda$. For $\lambda(u_j)>0$
the average $\nu_j(g_i)$ differs from $g_i$ by at most $\varepsilon$
on $\operatorname{supp}u_j$. Thus
\[
 \|A^*\mu_i-T\mu_i\|\le\|R\mu_i-\mu_i\|
 \le 2\|h_i-g_i\|_{L_1(\lambda)}+\varepsilon\lambda(K).
\]
This proves the strong operator approximation. Now apply
Lemma~\ref{l:W=E}(2).
\end{proof}

\begin{proof}[Proof of Theorem~\ref{t:rt-semigroup-embedding}]
Put $K=P^1$, adjoining an isolated identity $e$ if necessary.
Write $\mu\in C(K)^*$ as $\sum_x a_x\delta_x+\mu_c$, where
$a_x=\mu(\{x\})$ and $\mu_c$ is atomless. For $p\in P$ put
$T_p\mu=\sum_x a_x\delta_{px}+\mu_c$. By mutual singularity of the two parts,
$T_p$ is a positive contraction preserving probabilities, hence belongs
to $\E(C(K))$ by Proposition~\ref{p:CK-adjoint-density}.
The sum remains atomic, so $T_pT_q=T_{pq}$. For $f\in C(K)$ the function
$p\mapsto\langle f,T_p\mu\rangle=\sum_x a_xf(px)+\mu_c(f)$ is continuous
by right continuity and absolute uniform convergence.
Since $T_p\delta_e=\delta_p$ and $P$ is compact, we get an embedding.
\end{proof}

In particular, for $P=\Z^{\mathrm{D}(\Z)}$ this gives an embedding
$P\hookrightarrow\E(C(P))$. By Theorem~\ref{e:dist-not}(4), for every
such embedding and every dense subsemigroup $D\subseteq\Lambda(P)$,
some element of $D$ has image outside $\Lambda(\E(C(P)))$.

The failure of introversion of $\mathrm{D}(\Z)$, already shown in
\cite[p.~179]{BJM}, also follows from Theorem~\ref{e:dist-not}(2).

\begin{remark} \label{r:MAP-adjoint-density}
A Banach space has the \emph{metric approximation property} (MAP)%
\index[t]{metric approximation property}
if its identity is a strong operator limit of finite-rank contractions.
If $V$ has the MAP then $\E(V)=\Theta(V^*)$ in the weak$^*$ operator
topology, as follows from O.I.~Reinov~\cite[Corollary~3.3]{Reinov11}.
If $V^*$ has the MAP, every $T\in\Theta(V^*)$ is a strong operator
limit of adjoint contractions (M.~Daws, see~\cite[Proposition~1.1]{Reinov11}).
We can require finite rank as well. Indeed, if finite-rank contractions
$R_\alpha$ on $V^*$ converge strongly to the identity, then
$R_\alpha T\to T$ strongly. Given $\varepsilon>0$ and a finite-dimensional
subspace of $V^*$, E.~Oja and M.~P{\accent126 o}ldvere~\cite[Theorem~2.5]{OP07}
give a finite-rank operator $A$ on $V$ with $\|A\|\le1+\varepsilon$
such that $A^*$ agrees with $R_\alpha T$ on this subspace.
Now divide $A$ by $1+\varepsilon$. For the approximation of positive
finite-rank operators between dual Banach lattices see
A.~Lissitsin and E.~Oja~\cite[Theorem~5.6]{LiO11}.
\end{remark}

\section*{Notes to Chapter~\thechapter}

R.~Ellis introduced the enveloping semigroup in his study of distal
transformation groups~\cite{Ellis58,Ellis60}. His characterization of
distality is particularly striking. Although a pointwise limit of
translations may be discontinuous, distality is equivalent to the
purely algebraic condition that $E(X)$ be a group. Continuity of
all the elements of $E(X)$ characterizes weak almost periodicity
(R.~Ellis and M.~Nerurkar~\cite{ElNer}). The proof in
Theorem~\ref{t:E}(3) uses A.~Grothendieck's double limit
criterion~\cite{Groth52}.

The operator approach of K.~de Leeuw and I.~Glicksberg~\cite{LG1}
to weak almost periodicity leads naturally to compact semitopological
semigroups. In passing to right topological semigroups, the distinction
between an operator and its adjoint becomes important. The work of
K.~Witz~\cite{Wi} and H.D.~Junghenn~\cite{Ju} on operator
compactifications and the monograph of J.F.~Berglund, H.D.~Junghenn
and P.~Milnes~\cite{BJM} are basic references here.

In joint work with V.~Pestov and V.~Uspenskij~\cite[Theorem~4.5]{MPU01}
we answered a question of E.~Glasner. We proved that a topological
group $G$ is precompact iff $\RUC(G)=\WAP(G)$. Glasner~\cite[Theorem~8]{Glasner-new}
subsequently showed that one can replace $\WAP(G)$ by $\Tame(G)$
in this criterion.

For compact metrizable $G$-systems, E.~Glasner, V.~Uspenskij and
I~\cite[Theorem~1.2]{GMU08} proved that metrizability of $E(X)$ is
equivalent both to hereditary almost equicontinuity of $X$ and to
representability on an Asplund space. See Theorem~\ref{t:GMUnew}
for the semigroup version concerning HNS systems.

When does passage from $X$ to $P(X)$ preserve the enveloping semigroup?
For tame metrizable systems the affirmative answer goes back to
A.~K\"ohler~\cite[Theorem~5.3]{Ko} for a single transformation and
to E.~Glasner~\cite[Theorem~1.5]{Gl-tame} for group actions.
See Theorem~\ref{t:tame is inj} below.

In our work on affine compactifications~\cite{GM-AffComp13}, E.~Glasner
and I studied the same question for intermediate affine
compactifications. Example~\ref{t:Z-intro-generated} answers our
Problem~5.13 (arXiv version) for the acting group $\Z$. Both $Z$ and its non-injective
square are metrizable. The enveloping semigroup $E(Z)\cong Y$ cannot
be metrizable, since every metrizable semigroup compactification
is injective as a system (see \cite[Theorem~8.3, arXiv version]{GM-AffComp13} and
Theorem~\ref{t:tame-sc-case} below).

Theorems~\ref{p:not-E-gr} and~\ref{e:dist-not}(1)--(3) correspond to
Theorems~5.5 and~5.6 of~\cite{GM-AffComp13} (arXiv version). The distal compactification
of $\Z$ illustrates why admissibility matters. By
Theorem~\ref{t:rt-semigroup-embedding} its right topological group
embeds in some $\E(V)$, but by Theorem~\ref{e:dist-not}(4) no such
embedding takes the canonical copy of $\Z$ into the topological
center of $\E(V)$.

\chapter{Fragmentable and tame families of functions}
\label{s:Ban}

It is well known that the concept of fragmentability
\cite{JR,Nam,Fa} is very powerful in various aspects of Banach space theory.  Without any name it appears already in a paper of Namioka and Phelps \cite{NP}.

We recall a version for locally convex spaces.
As in \cite{Me-FragmCont98},
we say that a subset $A$ of a locally convex space (in
short, l.c.s.) $X$ is {\it fragmented} if, for every non-empty subset $B$ of $A$ and every element $\eps$ of the natural uniform structure of $X,$ there is a weakly
open subset $W$ of $X$ such that $B\cap W$ is non-empty and $\eps$-small.
For Banach spaces this is weak-to-norm fragmentability in the sense of
Jayne and Rogers \cite[p.~55]{JR}.

Suppose a compact $G$-system is represented on a Banach space $V$, and
let $X\subset V^*$ be its weak-star compact image. When the weak-star
and norm topologies coincide on $X$, we call $X$ a \emph{weak-star light subset}
of $V^*$ (Definition~\ref{d:light}(2)). More generally, for which
representations is the identity map from $(X,w^*)$ to $(X,\|\cdot\|)$
fragmented? Equivalently, when does every nonempty subset of $X$
have nonempty relatively weak-star open subsets of arbitrarily small
norm diameter?

For a given representation the criterion is that
$\{x\rest_W:x\in X\}$ be norm separable in $W^*$ for every separable
closed linear subspace $W$ of $V$. Indeed, apply
Theorem~\ref{t:countDetermined} below to the uniformly bounded family
of evaluations $B_V$ on $X$. Its supremum pseudometric is the norm
distance on $X$. A countable norm-dense subset of $B_W$ computes the
norm distance between restrictions to $W$. Conversely, every countable
subset of $B_V$ lies in the unit ball of its separable closed linear span.
For $X=B_{V^*}$ the restriction image is $B_{W^*}$ by Hahn--Banach,
so the criterion is precisely that $V$ be Asplund (Fact~\ref{f:Asp}).
For weak-star compact metrizable $X$ it reduces to norm separability
of $X$ itself, by Lemmas~\ref{fr-sep-0} and~\ref{l:unif-lind-fr}
(the closed norm entourages are weak-star closed).

Every point of continuity of this identity map is a point of
equicontinuity of the represented system, since the dual operators
are contractions (Lemma~\ref{l:ContPointsV}). In particular a weak-star light
image is equicontinuous. The fragmentability condition depends on
the representation. For the trivial action on $K=[0,1]$, the image
$t\mapsto\delta_t$ in $C(K)^*$ has norm distance $2$ between distinct
points and has no isolated points in the weak-star topology. The same
system has a norm-compact realization in $\R$.

A compact metrizable space $X$ with a jointly continuous action of a
topological group $G$ is hereditarily nonsensitive iff it admits a proper
representation on an Asplund space, equivalently iff $fG$ is a
fragmented family for every $f\in C(X)$. It is tame iff it admits a
proper representation on a Rosenthal space, equivalently iff every
$fG$ is eventually fragmented. Here proper means that the map of the
phase space is a topological embedding
\cite{GM-hns06,GMU08,GM-rose12,GM-Event-tame16}.

\sk
\section{Some properties of fragmentability}

The following definition is a generalized version of
{\it fragmentability}.

\begin{defin} \label{def:fr} \cite{JOPV,Me-FRepres03}
	Let $(X,\tau)$ be a topological space and let $(Y,\mu)$ be a uniform space.
	$X$ is {\em $(\tau,\mu)$-fragmented\/} by a
	(not necessarily continuous) function $f\colon  X \to Y$ if for every nonempty subset $A$ of $X$ and every $\eps
	\in \mu$ there exists an open subset $O$ of $X$ such that $O \cap
	A$ is nonempty and the set $f(O \cap A)$ is $\eps$-small in $Y$.
	We also say in that case that the function $f$ is {\em
		fragmented\/}\index{fragmented!function}. Notation: $f \in {\mathcal F}(X,Y)$, whenever the
	uniformity $\mu$ is understood.
	If $Y=\R$ then we write simply ${\mathcal F}(X)$.

\end{defin}

In Definition \ref{def:fr} when $Y=X, f={id}_X$ and $\mu$ is a
metric uniform structure, we get the usual definition of
fragmentability (more precisely, $(\tau,\mu)$-fragmentability), \cite{JR}.
Implicitly it already appears in a work of Namioka and Phelps \cite{NP}
 which deals
with a characterization of Asplund Banach spaces $V$ in terms of (weak$^*$,norm)-fragmentability (Fact \ref{f:Asp}),
whence the name
\emph{Namioka-Phelps spaces}
in the locally convex version of Asplund spaces given in Definition \ref{NP} below.

\sk
A map $f\colon X\to Y$ has the \emph{point of continuity property}
(PCP), or is \emph{barely continuous} \cite{Michael-Namioka76}, if
$f\rest_A$ has a point of continuity for every nonempty closed subset
$A\subset X$. We denote the set of such real valued maps by $B'_r(X)$.

\begin{lem} \label{simple-fr}  \
	\begin{enumerate}
\item It suffices to test closed subsets $A\subset X$ and entourages
from a subbase of $\mu$.
		\item
		Let $\al\colon  X \to Z$ be a continuous map.
		If $f\colon  Z \to (Y,\mu)$ is a fragmented map then
		the composition $f \circ \al\colon  X \to (Y,\mu)$ is also fragmented.
			\item  (heredity) If $X$ is $(\tau,\mu)$-fragmented by a function $f\colon  X \to Y$ then every subspace $X_1 \subset X$ is
			$(\tau,\mu)$-fragmented by the restriction function $f|_{X_1} \colon  X_1 \to Y$.
			\item Every barely continuous (in particular, every continuous) $f$ is $(\tau,\mu)$-fragmented.

		\item
If $f_i\colon X_i\to(Y_i,\mu_i)$ is fragmented for every $i\in I$,
so is $\prod_i f_i\colon\prod_i X_i\to\prod_i Y_i$ for the product
topology and product uniformity.
		\item
		\label{l-quot-fr} \cite[Lemma 2.3.4]{GM-rose12}
Let $F\colon X_1\to X_2$ be a continuous surjection of compact spaces,
$f\colon Y_1\to Y_2$ a uniformly continuous map of uniform spaces and
$\phi_i\colon X_i\to Y_i$ maps such that $f\circ\phi_1=\phi_2\circ F$.
If $\phi_1$ is fragmented, then so is $\phi_2$.

		\item \label{l:factor}
		Let $\a\colon  X \to X'$ be a continuous onto map between compact
		spaces. Assume that $(Y, \mu)$ is a uniform space, $f\colon  X \to Y$
		and $f'\colon  X' \to Y$ are maps such that $f' \circ \a=f$. Then $f$
		is a fragmented map iff $f'$ is a fragmented map.

		\item  \label{l:FinUnion}
		Let $Y_1,\ldots,Y_n$ be a finite closed cover of $X$.
		If $f\colon X\to (Y,\mu)$ is fragmented on each $Y_i$, then $f$ is fragmented on $X$.
	\end{enumerate}
\end{lem}
\begin{proof}
(1) An open set meeting $\overline A$ meets $A$. For a finite
intersection of subbasic entourages shrink the nonempty relatively
open piece successively, once for each entourage.

(2) Pull back a fragment of $\al(A)$ to $A$. This gives (3) for
the inclusion map. For (4) use a point of continuity on $\overline A$.
For (5) apply (2) to each coordinate projection of the domain and
use (1) for the product uniformity.

(6) Given a nonempty closed $A\subseteq X_2$, choose by Zorn's
lemma a minimal compact $M\subseteq X_1$ with $F(M)=A$
(cf.~\cite[Lemma~4.8]{Me-FragmCont98}). For any entourage $\eps$
of $Y_2$, fragment $M$ with respect to $(f\times f)^{-1}(\eps)$.
This gives a nonempty relatively open $V\subseteq M$ with
$f\phi_1(V)$ $\eps$-small. By minimality,
$A\setminus F(M\setminus V)$ is nonempty. It is relatively open
in $A$ and its $\phi_2$-image lies in $f\phi_1(V)$.

(7) Apply (2) and (6) with the identity map of $Y$.

(8) Fix a nonempty $A\subset X$ and $\eps\in\mu$. The relatively
closed sets $A\cap Y_i$ cover $A$, so one of them contains a nonempty
relatively open subset $U$ of $A$. Fragment $U$ using $f\rest_{Y_i}$.
The resulting piece is relatively open in $A$, giving
\begin{equation}\label{e:fr1}
  \emptyset\ne O\cap A,\qquad f(O\cap A)\ \text{is $\eps$-small}
  \qquad\text{for some open }O\subset X.
\end{equation}
\end{proof}

\begin{exer}\label{exe:scattered-uniformity}
	A topological space $(X,\tau)$ is \emph{scattered} (every nonempty
	subspace has an isolated point) iff $X$ is $(\tau,\xi)$-fragmented
	for every uniformity $\xi$ on the underlying set $X$.
\end{exer}
\begin{proof}
An isolated point gives a singleton fragment for any entourage.
Conversely, apply fragmentability to the diagonal entourage of the
discrete uniformity.
\end{proof}

The next lemma provides a key to understanding the connection
between fragmentability and separability properties.

\begin{lem} \label{fr-sep-0}
	Let $(X,\tau)$ be a second countable space and $(Y,\rho)$ a
	pseudometric space. Suppose that $X$ is $(\tau, \rho)$-fragmented
	by a surjective map $f\colon  X \to Y$. Then $Y$ is separable.
\end{lem}

\begin{proof}
	Assume (to the contrary) that the pseudometric space $(Y,\rho)$ is not
	separable. Then there exist an $\eps >0$ and an uncountable subset
	$H$ of $Y$ such that
	$\rho (h_1,h_2) > \eps$ for all distinct $h_1,h_2 \in H$. Choose a
	subset $A$ of $X$ such that $f(A)=H$ and $f$ is bijective on $A$.
	Choose a countable base of $A$ and remove the union of its countable
	members. The remainder $M$ is uncountable. Every basic neighborhood
	of a point of $M$ meets $M$ in uncountably many points.
	Fragmentability gives a nonempty relatively open piece of $M$ with
	$\eps$-small image. Since $f$ is injective on $A$ and $H$ is
	$\eps$-separated, this piece must be a singleton, a contradiction.
\end{proof}

\subsection{Baire class one functions}\label{s:fr-baire}

A function $f\colon X\to Y$ is
{\em of Baire class 1} or more briefly {\em Baire 1} if the
inverse image of every open set in $Y$ is $F_\sigma$ (the union of countably many closed sets) in $X$.  %
In general a Baire 1 function need not be the same as
a limit of a sequence of continuous
functions.
The following results are well known. Mainly they are classical
and come from R. Baire. See for example \cite{Dulst, GMU08}.

\begin{fact} \label{l:Baire1} \
	\ben
	\item
	If $Y$ is metrizable and $\{f_n \colon  X \to Y\}_{n \in \N}$ is a
	sequence of continuous functions converging pointwise to $f \colon  X
	\to Y$ then $f$ is Baire 1.
	\item
	If $X$ is separable and metrizable then a real valued function $f\colon  X \to \R$
	is Baire 1 if and only if $f$ is a pointwise limit of a sequence of
	continuous functions.
	\een
\end{fact}

We denote by $\calB_1(X)$ the space of all real valued Baire 1
functions on $X$ equipped with the pointwise convergence topology.
That is, $\calB_1(X)$ is a topological subspace of the product
space $\R^X$.
As usual, a space is {\em Baire} if the intersection of any
countable family of dense open sets is dense.
{\it Hereditarily
	Baire} means that every closed subspace is a Baire space.

\begin{lem} \label{l:fr-cont-1}
	If
	$f\colon X \to Y$ is fragmented, where $(X,\tau)$ is a Baire space and
	$(Y,\rho)$ is a pseudometric space, then $f$ is continuous at the
	points of a dense $G_{\delta}$ subset of $X$.
\end{lem}
\begin{proof}
For $\ep>0$ let $O_{\ep}$ be the union of all open sets $V\subset X$
with $\diam_{\rho} f(V)\leq\ep$. Every nonempty open subset contains
such a nonempty $V$ by fragmentability, so $O_{\ep}$ is dense.
By the Baire property $\bigcap_{n\geq 1}O_{1/n}$ is dense, and
$f$ is continuous at every point of this intersection.
\end{proof}

\begin{lem} \label{Baire-1}
	Let $(X,\tau)$ be a hereditarily Baire (e.g., Polish, or compact)
	space, $(Y,\rho)$ a pseudometric space. Consider the following
	assertions:
	\begin{enumerate}
		\item [(a)]
		$X$ is $(\tau,\rho)$-fragmented by $f\colon  X \to Y$;
		\item [(b)]
		$f$ is barely continuous;
		\item [(c)]
		$f$ is of Baire class 1.
	\end{enumerate}
	\ben
	\item
	Then $(a) \Leftrightarrow (b)$.
	\item
	If $X$ is Polish and $Y$ is a separable metric space then
	$(a)
	\Leftrightarrow (b) \Leftrightarrow~(c).$
	\een
\end{lem}
\begin{proof}
	Apply Lemma~\ref{l:fr-cont-1} on each nonempty closed subspace
	for (a) $\Rightarrow$ (b), and Lemma~\ref{simple-fr}(4) for the converse.

	The equivalence (b) $\Leftrightarrow$ (c) for Polish $X$ and
	separable metric space
	$Y$ is well known (see \cite[Theorem 24.15]{Kech})
	and goes back to Baire.
\end{proof}

\begin{cor} \label{c:fr=B1} \
	\ben
	\item ${\mathcal F}(X)=B_r'(X)$
	for every compact space $X$.
	\item ${\mathcal F}(X)=\calB_1(X)=B_r'(X)$
	for every Polish space $X$.
	\een
\end{cor}

\sk

\begin{fact}\label{f:DulstLemmas}
	\cite[Lemma~2.2(8)]{GM-Event-tame16} (see also \cite[Cor.~1D]{BFT}
	and \cite[Lemma~3.7]{Dulst}).
	Let $X$ be a hereditarily Baire space and $f\colon X\to\R$ a function.
	The following are equivalent.
	\ben
	\item $f$ has the point of continuity property (equivalently, $f$ is fragmented).
	\item For every nonempty closed subset $K\subset X$ and $a<b$ in $\R$ the sets
	$K \cap \{f \leq a\}$, $K \cap \{f \geq b\}$
	are not both dense in $K$.
	\een
\end{fact}

\begin{lem} \label{l:unif-lind-fr}
	\emph{(A version of \cite[Prop. 3.10]{Me-FragmCont98}) }
	Let $(X,\tau)$ be a hereditarily Baire space and $\xi$ a uniformity on the set $X$.
	Assume that $(X, \xi)$ is uniformly Lindel\"{o}f (e.g., $\xi$-separable)
	and that there exists
	a base for the uniformity $\xi$ consisting of $\tau$-closed subsets of $X \times X$.
	Then $X$ is $(\tau, \xi)$-fragmented.
\end{lem}
\begin{proof}
Fix a nonempty closed $A\subset X$ and $\eps\in\xi$. Choose a closed
symmetric entourage $\delta$ with $\delta^2\subset\eps$.
Countably many $\delta$-balls cover $X$ and each is $\tau$-closed.
By the Baire property of $A$, one ball contains a nonempty relatively
open piece of $A$. This piece is $\eps$-small.
\end{proof}

\begin{lem}\label{l:fr}\label{f:WeakCompFrInBan}
\cite[Proposition~3.5]{Me-FragmCont98}
Every weakly compact subset $X$ of a locally convex space $V$
is fragmented by the natural uniformity of $V$ for the relative
weak topology on $X$. In particular, weakly compact subsets of
Banach spaces are weak-to-norm fragmented.
\end{lem}
\begin{proof}
The topology of $V$ is that of uniform convergence on equicontinuous
subsets of $V^*$ \cite[Ch.~IV, 1.5, Cor.~4]{Schaefer}. By the
Alaoglu--Bourbaki theorem we may take these sets $K$ weak-star
compact. Evaluation on $K\times X$ is separately continuous. Thus
$K$ is a fragmented family on $X$ by Lemma~\ref{l:FrFa}(1) below.
Apply Lemma~\ref{simple-fr}(1).
\end{proof}

\sk
\subsection{Fragmented families}

\begin{defn} \label{d:fr-family} \
	\ben
	\item
	A family $F$ of maps from $(X,\tau)$ to $(Y,\mu)$ is
	\emph{fragmented}\index[t]{fragmented family} if the open set in Definition~\ref{def:fr}
	can be chosen simultaneously for all $f\in F$. Thus for each
	nonempty $A\subset X$ and $\eps\in\mu$ there is an open $O$ meeting
	$A$ such that $f(O\cap A)$ is $\eps$-small for every $f\in F$.
	Equivalently, the mapping
	$$
	\pi_{\sharp}\colon  X \to Y^{F}, \hskip 0.4cm
	\pi_{\sharp}(x)(f)=f(x)
	$$
	is $(\tau, \mu_U)$-fragmented, where $\mu_U$ is the uniform structure of
	uniform convergence on the set $Y^{F}$ of all mappings
	from ${F}$ into $(Y, \mu)$.

	\item
	The family $F$ is \emph{barely continuous} if every nonempty
	closed subset $A\subset X$ contains a
	point $a\in A$ such that ${F}_A =\{f
	\upharpoonright_A\colon  f\in {F} \}$ is equicontinuous at $a$.
	\een
\end{defn}

\begin{remark} \label{r:Bairly}
If $\mu$ is pseudometrizable, so is the uniformity $\mu_U$ in
Definition~\ref{d:fr-family}. Hence on a hereditarily Baire space $X$,
$F$ is fragmented iff it is barely continuous (Lemma~\ref{Baire-1}(1)).
If $F$ is fragmented, Lemma~\ref{l:fr-cont-1} applied to $\pi_\sharp$
gives a dense $G_\delta$ subset $D$ of $X$ at each point of which
$F$ is equicontinuous. The evaluation $F\times X\to Y$ is then
jointly continuous at every point of $F\times D$ when $F$ carries
the pointwise topology. Indeed, equicontinuity controls the change
in $x$ uniformly over $F$, and evaluation at fixed $x$ is continuous.
\end{remark}

\begin{lem} \label{l:FrFam}  \
	\begin{enumerate}
\item For a family it suffices to test closed sets and subbasic entourages.
\item If $\al\colon X\to Z$ is continuous and $F$ is a fragmented
family on $Z$, then $\{f\circ\al:f\in F\}$ is fragmented on $X$.
\item Every barely continuous (in particular, every equicontinuous)
family is fragmented.
\item If $F_i$ is a fragmented family of maps $X_i\to(Y_i,\mu_i)$
for each $i\in I$, the family of product maps
$\prod_i f_i\colon\prod_i X_i\to\prod_i Y_i$, $f_i\in F_i$, is
fragmented for the product topology and product uniformity.

	\end{enumerate}

\end{lem}
\begin{proof}
For (1)--(3) apply Lemma~\ref{simple-fr}(1),(2),(4) to
$\pi_\sharp$ of Definition~\ref{d:fr-family}(1). Indeed, subbasic
entourages of $Y$ give a subbase for uniform convergence by imposing
the same condition at every $f\in F$. In (4) each coordinate family
is a pullback of $F_i$ by a projection. Apply (2) and (1).
\end{proof}

\begin{defin}[Sensitivity and fragmentability]  \label{d:sens-new}
	We say that a family of functions $F=\{f\colon  (X,\tau)
	\to (Y,\mu) \}$ is {\it non-sensitive} if for every given $\eps \in \mu$ there exists a nonempty open subset $O \subset X$ such that $f(O)$ is $\eps$-small for every $f \in F$. Hereditarily non-sensitive (HNS, for short) means that for every nonempty subset $X_0 \subset X$ the family $F$ restricted on $X_0$ is NS.
\end{defin}

\begin{lem} \label{l:HNS=fragm}
A family $F$ of maps from $(X,\tau)$ to $(Y,\mu)$ is fragmented iff
its restriction to each nonempty closed subspace of $X$ is nonsensitive.
\end{lem}
\begin{proof}
Apply Definition~\ref{d:sens-new} and Lemma~\ref{l:FrFam}(1).
\end{proof}

Fragmented families, like equicontinuous families, are stable
under pointwise closures as the following lemma shows.

\begin{lem} \label{l:fr-f-cls}
	Let $F=\{f\colon  (X,\tau) \to (Y,\mu) \}$ be a fragmented
	family of functions. Then the pointwise closure
	$\bar{F}$ of $F$ in $Y^X$ is also a $(\tau,
	\mu)$-fragmented family.
\end{lem}
\begin{proof}
Given an entourage $\eps$, choose a closed entourage
$\delta\subseteq\eps$. On a common $\delta$-small fragment of a
nonempty $A\subseteq X$, the condition $(f(x),f(y))\in\delta$
for each pair $x,y$ passes to pointwise limits.
\end{proof}

\begin{lem} \label{r:fr1} \cite{GM-hns06,GM-rose12}
	\ben
	\item
	Let $\a\colon  X \to X'$ be a continuous onto map between compact
	spaces. Assume that $(Y, \xi)$ is a uniform space, $F:=\{f_i\colon  X \to Y\}_{i \in I}$
	and $F':=\{f'_i\colon  X' \to Y\}_{i \in I}$ are families such that $f'_i \circ \a=f_i$ for every $i \in I$. Then $F$ is a fragmented family iff $F'$ is a fragmented family.

	\item
	Let $p\colon  X \to Y$ be a map from a topological space $X$ into a
	compact space $Y$. Suppose that $\{f_i\colon  Y \to Z_i\}_{i \in I}$ is
	a system of continuous maps from $Y$ into Hausdorff uniform spaces
	$Z_i$ such that it separates points of $Y$ and $f_i \circ p \in
	{\mathcal F}(X,Z_i)$ for every $i \in I$. Then $p \in {\mathcal F}(X,Y)$.
	\item When $Y$ is compact with its unique compatible uniformity $\mu$ then $p\colon  X \to Y$ is fragmented if and only if
	$f \circ p\colon  X \to \R$ is fragmented for every $f \in C(Y)$.
	\een
\end{lem}
\begin{proof}
(1) Apply Lemma~\ref{simple-fr}(7) to the evaluation maps into
$Y^I$ with the uniformity of uniform convergence.

(2) The diagonal map $Y\to\prod_i Z_i$ is an embedding by compactness.
Thus the pullbacks of the entourages of the $Z_i$ form a subbase for
the compatible uniformity of $Y$. Apply Lemma~\ref{simple-fr}(1).

(3) The scalar tests suffice by (2). Conversely, each $f\in C(Y)$ is
uniformly continuous, so $f\circ p$ is fragmented whenever $p$ is.
\end{proof}

\begin{lem} \label{l:FrFa} \emph{(cf.~\cite[Lemma~2.4]{GM-Event-tame16})}
	\ben
	\item
	Suppose $F$ is a compact space, $X$ is {\accent20 C}ech-complete,
	$Y$ is a uniform space %
	and we are given a separately continuous map $w\colon  F \times X \to Y$.
	Then the naturally associated family
	$\tilde{F}:=\{\tilde{f}\colon  X \to Y\}_{f \in F}$ is fragmented, where $\tilde{f}(x) = w(f,x)$.
	\item
	Suppose $F$ is compact metrizable, $X$ is hereditarily Baire
	and $M$ is a metric space. Let $w\colon F\times X\to M$ be a map
	such that $w(\cdot,x)$ is continuous on $F$ for each $x\in X$.
	Suppose there is a dense subset $D\subset F$ such that
	$w(s,\cdot)$ is continuous on $X$ for every $s\in D$.
	Then $\tilde F=\{w(s,\cdot):s\in F\}$ is fragmented.
		\item
	\emph{(A version of Osgood's theorem)}
	Let $f_n\colon  X \to \R$ be a pointwise convergent sequence of continuous functions on a
	hereditarily Baire space $X$.
	Then $\{f_n:n\in\N\}\cup\{\lim_n f_n\}$ is a fragmented family.
	\een
\end{lem}
\begin{proof}
(1) Take a family of uniformly continuous maps $\varphi_i$ into
metric spaces generating the uniformity on $Y$. For each nonempty
closed $A\subset X$, Namioka's theorem \cite{Na-jct} gives a point
$a\in A$ such that $\varphi_i\circ w$ on $F\times A$ is jointly
continuous at all points of $F\times\{a\}$. Compactness of $F$
gives a relative neighborhood of $a$ on which all the sections of
$\varphi_i\circ w$ have arbitrarily small oscillation. Apply
Lemma~\ref{l:FrFam}(1) to the resulting subbasic entourages.

(2) For separable $M$ this follows from \cite[Proposition~2.4]{GMU08}
applied on each closed subspace of $X$. For general $M$, fix a
compatible metric $d$ on $F$, a nonempty closed $A\subset X$, and
$\eps>0$. For $n\geq1$ let $A_n$ consist of the $x\in A$ for which
\[
 d_M(w(s,x),w(t,x))\leq\eps/4
 \quad\text{whenever }s,t\in D\text{ and }d(s,t)<1/n.
\]
Each $A_n$ is closed in $A$ by continuity of the sections indexed by
$D$. They cover $A$ by uniform continuity of each $w(\cdot,x)$ on $F$.
Some $A_n$ contains a nonempty relatively open piece $U$ of $A$.
By density and continuity in the parameter, the same bound holds for
$x\in U$ and $s,t\in F$ with $d(s,t)<1/n$. Choose a finite
$1/(2n)$-net in $D$ for $F$. Shrink $U$ to a nonempty relatively
open piece on which each section indexed by the net has oscillation
less than $\eps/4$. Comparison with a net point shows that every
section has oscillation at most $3\eps/4$ there.

(3) Apply (2) with $F=\N\cup\{\infty\}$ the convergent sequence,
$D=\N$, $w(n,x)=f_n(x)$ and $w(\infty,x)=\lim_n f_n(x)$.
\end{proof}

\sk

\begin{defin}
	\label{d:ev-fr}  We say that a family of functions
	$F=\{f\colon  (X,\tau) \to (Y,\mu) \}$ is
	\emph{eventually fragmented}\index[t]{eventually fragmented family} if every sequence in $F$ has a subsequence
	which is a fragmented family on $X$.
\end{defin}

\begin{defin}
	Let $F$ be a bounded subset in a Banach space $V$.\label{d:AspSubsetInBan} We say that it is an \textit{Asplund subset}\index[t]{Asplund subset} (\textit{tame subset}) if it is a fragmented family (resp., eventually fragmented family) of functions on the weak-star compact unit ball $B_{V^*}$ of the dual space $V^*$.
\end{defin}

Namioka \cite{Nam} gave a kind of duality between uniform separability and pointwise metrizability.

\begin{thm} \label{NamiokaDuality1} \emph{(Namioka \cite[Theorem 4.1]{Nam})}
	Let $F\subset\R^X$ be a uniformly bounded family of maps.
	The following are equivalent:
	\ben
	\item The pseudometric space $(X,\rho_F)$ is separable, where
	$$
	\rho_F(x_1,x_2):=\sup \{|f(x_1)-f(x_2)|: \ f \in F\}.
	$$
	\item The pointwise closure $\cls_p(F)$ is a metrizable subspace of $\R^X$.
	\een
\end{thm}
\begin{proof}
Let $K=\cls_p(F)$. The common bound puts $K$ in a compact product
of intervals, so $K$ is compact.

(1) $\Rightarrow$ (2). Every $u\in K$ satisfies
$|u(x)-u(y)|\leq\rho_F(x,y)$. Hence restriction to a countable
$\rho_F$-dense subset of $X$ separates the points of $K$ and embeds
$K$ into a countable product of real lines.

(2) $\Rightarrow$ (1). The map $x\mapsto e_x\in C(K)$, where
$e_x(u)=u(x)$ for $u\in K$, satisfies
$\|e_x-e_y\|_\infty=\rho_F(x,y)$ by density of $F$ in $K$.
Since $K$ is compact metrizable, $C(K)$ is norm separable, and so
is its subspace $\{e_x:x\in X\}$.
\end{proof}

The following countable determination theorem is the formulation of
\cite[Theorem~2.6, arXiv version]{GM-MoreTame18}, based on
\cite[Theorems~3.4 and~3.6]{Nam}.

\begin{thm}\label{t:countDetermined}
Let $F$ be a bounded family of continuous maps from a compact space
$X$ into a pseudometric space $(Y,d)$. The following are equivalent.
\ben
\item $F$ is fragmented.
\item Every countable subfamily of $F$ is fragmented.
\item For every countable $K\subseteq F$ the pseudometric
$\rho_{K,d}(x,y)=\sup_{f\in K}d(f(x),f(y))$ makes $X$ separable.
\een
\end{thm}
\begin{proof}
(1) implies (2). For (2) $\Rightarrow$ (3) pass to the metric
identification of $Y$. The evaluation map $\pi\colon X\to Y^K$
has compact metrizable image $X_K$ in the product topology. By (2)
it is fragmented for the supremum metric on the range. Hence the
identity of $X_K$ from the product topology to the supremum metric
is fragmented by Lemma~\ref{simple-fr}(7). Apply Lemma~\ref{fr-sep-0}
and pull the pseudometric back by $\pi$.

(3) $\Rightarrow$ (1). Otherwise there are a nonempty closed
$A\subseteq X$ and an $\eps>0$ such that in each nonempty relatively
open $V\subseteq A$ some $f\in F$ takes two values at distance
$>\eps$. Starting with $V_\emptyset=A$, choose for each finite
binary string $s$ such an $f_s$ on $V_s$. By continuity and
regularity choose nonempty relatively open $V_{s0},V_{s1}$ with
closures in $V_s$ such that
$d(f_s(x),f_s(y))>\eps$ on
$\overline{V_{s0}}\times\overline{V_{s1}}$.
By compactness choose a point in the intersection of the closures
along each infinite branch. At the first split the two points are
separated by $f_s$. Thus for the countable family $K=\{f_s\}$
these points form an uncountable $\eps$-separated set for
$\rho_{K,d}$, a contradiction.
\end{proof}

The following lemma is a reformulation of Namioka's result in terms of fragmented families.

\begin{lem} \label{NamiokaDuality2} (Namioka \cite[Theorem 3.4]{Nam})
	Let $F \subset C(K)$ be a bounded family of continuous functions on a compact space $K$.
	The following are equivalent:
	\ben
	\item $F$ is a fragmented family of functions on $K$.
	\item The pseudometric space $(K,\rho_A)$ is separable for every countable $A \subset F$.
	\item The pointwise closure $\cls_p(A)$ is metrizable in $\R^K$
	for every countable (equivalently, norm separable) $A\subset F$.
	\een
\end{lem}
\begin{proof}
Theorem~\ref{t:countDetermined} gives (1) $\Leftrightarrow$ (2).
Apply Theorem~\ref{NamiokaDuality1} to each $A$ for
(2) $\Leftrightarrow$ (3). A norm-dense subset of $A$ has the same
pointwise closure as $A$.
\end{proof}

\begin{lem} \label{l:wcompAsps}
	Every weakly compact subset $Y$ in a Banach space $V$ %
	is an Asplund subset. %
\end{lem}
\begin{proof}
The evaluation $Y_w\times(B_{V^*},w^*)\to\R$ is separately
continuous and both spaces are compact. By Lemma~\ref{l:FrFa}(1) the
family indexed by $Y$ is fragmented on $B_{V^*}$, as required by
Definition~\ref{d:AspSubsetInBan}.
\end{proof}

The following lemma will be a useful technical tool in the proof of Theorem \ref{t:general}.

\begin{lem} \label{l:use-old}
	For each $n\in\N$ let $F_n,Q_n$ be bounded subsets of
	$\ell_\infty(X)$ on a topological space $X$. Suppose
	$\eta_n:=\sup_{q\in Q_n}\|q\|_\infty\to0$ and put
	$M:=\bigcap_{n\in\N}(F_n+Q_n)$. Then the following hold.
	\begin{enumerate}
		\item if every $F_n$ is fragmented on $X$ then also $M$ is fragmented on $X$.
		\item if every $F_n$ is eventually fragmented on $X$ then also $M$ is eventually fragmented on $X$.
		\item if every $F_n$ has DLP on $X$ then also $M$ has DLP on $X$.
		\item If $F_n,Q_n\subset C(X)$ and every $F_n$ is relatively
		weakly compact in $C(X)$, then $M$ is relatively weakly compact.
		\item if every $F_n$ is precompact in $C(X)$ then also $M$ is precompact.
	\end{enumerate}
\end{lem}
\begin{proof}
(1) Fix a nonempty $A\subset X$ and $\eps>0$. Choose $n$ with
$\eta_n<\eps/4$. On a nonempty relatively open piece of $A$ every
$h\in F_n$ has oscillation less than $\eps/2$. Every $m\in M$ has
the form $h+q$ with $h\in F_n$ and $q\in Q_n$. Its oscillation on
the same piece is at most $\eps/2+2\eta_n<\eps$.

(2) Given a sequence $(m_i)$ in $M$, write
$m_i=h_i^{(n)}+q_i^{(n)}$ with $h_i^{(n)}\in F_n$ and
$q_i^{(n)}\in Q_n$ for every $i,n$. Starting with $I_0=\N$, choose
successive infinite subsets $I_n\subset I_{n-1}$ such that
$\{h_i^{(n)}:i\in I_n\}$ is fragmented. This is possible by eventual
fragmentability of $F_n$. Choose $i_k\in I_k$ with $i_{k+1}>i_k$.
For each fixed $n$, all $i_k$ with $k\geq n$ belong to $I_n$.
Thus the family $H_n:=\{h_{i_k}^{(n)}:k\in\N\}$ has a fragmented
tail. Each of its finitely many remaining members is individually
fragmented, by applying eventual fragmentability of $F_n$ to a
constant sequence. A finite union of fragmented families is
fragmented, by successively shrinking the relatively open piece.
Hence $H_n$ is fragmented for every $n$. Since
$\{m_{i_k}:k\in\N\}\subset\bigcap_n(H_n+Q_n)$, (1) shows that this
single subsequence is a fragmented family.

(3) Suppose $(m_i)$ in $M$ and $(x_j)$ in $X$ give distinct
iterated limits $a,b$ for $m_i(x_j)$. Fix $n$ with $2\eta_n<|a-b|$
and write $m_i=h_i+q_i$ with $h_i\in F_n$ and $q_i\in Q_n$ for all
$i$. By boundedness, pass to a subsequence of columns on which
every row of $(h_i(x_j))$ converges, then to a subsequence of rows
on which every retained column and the sequence of row limits
converge. Pass once more to a subsequence of columns so that the
column limits converge. The two iterated limits for $h_i(x_j)$
are equal by the DLP of $F_n$. The corresponding limits for
$m_i(x_j)$ are still $a,b$, each within $\eta_n$ of this common
limit, a contradiction.

(4) Apply (3) and Fact~\ref{f:GrothDLP}(1), using the boundedness of
$M$ and the continuity of its members.

(5) Each $m\in M$ is a uniform limit of continuous approximants
from the $F_n$, so $m\in C(X)$. Given $\eps>0$, choose $n$ with
$\eta_n<\eps/2$. A finite $\eps/2$-net for $F_n$ is an $\eps$-net
for $M$.
\end{proof}

\begin{cor} \label{l:use}
	Let $K$ and $K_n$ be %
	bounded subsets of a Banach space $V$ such that
	$$
	K \subset K_{n} + c_n B_V \ \ \forall n \in \N,
	$$
	where, $c_n >0$ and  $\lim c_n =0$.
	\begin{enumerate}
		\item If $K_n$ are Asplund subsets in $V$ then $K$ is an Asplund subset in $V$.

		\item If $K_n$ are tame subsets in $V$ then $K$ is a tame subset in $V$.

		\item If $K_n$ are relatively weakly compact then $K$ is relatively weakly compact.
		\item If $K_n$ are relatively compact then $K$ is relatively compact.
	\end{enumerate}
\end{cor}
\begin{proof}
Apply Lemma~\ref{l:use-old} on $X=(B_{V^*},w^*)$ using the
canonical isometry $J\colon V\to C(X)$, $J(v)(\phi)=\phi(v)$.
Indeed, $J(K)\subset J(K_n)+c_nJ(B_V)$ for every $n$. The range of
$J$ is a closed linear subspace and $J$ is a weak homeomorphism
onto its range.
\end{proof}

Item (3) about the weak compactness, is a well known result of Grothendieck. Item (1) (with a different proof) can be found in \cite{Fa}.

\sk
\subsection{HNS and tame right topological semigroups}
\label{s:semigroups}

Compact semitopological semigroups are closely related to WAP
systems. HNS and tame systems (Sections~\ref{s:HNS} and~\ref{s:tame})
give rise to two further classes of compact right topological
semigroups \cite{GM-hns06,GM-rose12,GM-AffComp13}.

\begin{defin} \label{d:sem2} \cite{GM-AffComp13}
	A compact admissible right topological semigroup $P$ is said to be:
	\ben
	\item  \emph{tame}\index{semigroup!tame} if the left translation $\lambda_a\colon  P \to P$ is a fragmented map for every $a \in P$.
	\item  \emph{HNS-semigroup}\index{semigroup!HNS} (\emph{$\F$-semigroup} in \cite{GM-hns06}) if %
	$\{\lambda_a \colon  P \to P\}_{a \in P}$ is a fragmented family of maps.
	\een
\end{defin}

Both classes are closed under factors. Indeed, if $q\colon P\to Q$ is
a continuous surjective homomorphism of compact right topological
semigroups, then $q\lambda_a=\lambda_{q(a)}q$. The image of the
topological center of $P$ lies in that of $Q$, since $q$ is a quotient
map. Thus admissibility passes to $Q$. Postcomposition with the
uniformly continuous map $q$ and Lemma~\ref{r:fr1}(1) give the HNS
assertion. For tameness apply Lemma~\ref{simple-fr}(6) to each $a\in P$.
The following lemma gives the inclusions
\[
 \{\text{compact semitopological semigroups}\}\ \subseteq\
 \{\text{HNS-semigroups}\}\ \subseteq\ \{\text{tame semigroups}\}.
\]

\begin{lem} \label{t:F} \
	\ben
	\item
	Every compact semitopological semigroup $P$ is a HNS-semigroup.
	\item
	Every HNS-semigroup is tame.
	\item
	If $P$ is a \emph{metrizable} compact right topological
	admissible semigroup
	then $P$ is a HNS-semigroup.

	\een
\end{lem}
\begin{proof}
(1) Apply Lemma~\ref{l:FrFa}(1) to multiplication $P\times P\to P$.
(2) Each member of a fragmented family is fragmented.
(3) Right topologicity gives continuity of $a\mapsto ax$ for each
$x\in P$. Admissibility gives a dense set $\Lambda(P)$ of parameters
$a$ for which $x\mapsto ax$ is continuous. Apply Lemma~\ref{l:FrFa}(2).
\end{proof}

\begin{question}\label{q:smallSC}\openquestionindex{q:smallSC}{(e) proper Fr\'echet--Urysohn semigroup compactifications of nonseparable metrizable groups}
	Which topological groups $G$ admit a proper right topological
	semigroup compactification $\alpha\colon G\to P$ with $P$
	(a) semitopological, (b) tame, (c) HNS, (d) metrizable, or
	(e) Fr\'echet--Urysohn?
\end{question}

\begin{remark}\label{r:smallSC}
In Question~\ref{q:smallSC}, proper means that $\alpha$ is a
topological embedding. By Definition~\ref{d:semcomp}(1) the induced
action of $G$ on $P$ is separately continuous. In the dynamical
version (Definition~\ref{d:semcomp}(2)) this action is jointly
continuous. The two versions agree for {\accent20 C}ech-complete groups,
in particular for Polish groups, by Theorem~\ref{p:r=d}.

\smallskip
\noindent\emph{General case.}
(a) holds iff $\WAP(G)$ determines the topology of $G$, equivalently
iff $G$ is reflexively representable (Fact~\ref{fact2.2}). Here and
below an algebra determines the topology if it separates points from
closed sets. For topological groups $\WAP(G)\subseteq\RUC(G)$
(Theorem~\ref{c-waplight}).

\smallskip
\noindent
(b) holds iff $\Tame_{s.c}(G)$ determines the topology, and (c)
holds iff $\Asp_{s.c}(G)$ does. In the dynamical version the
corresponding algebras are $\Tame(G)$ and $\Asp(G)$.
Indeed, for either class take the universal compactification in
Remark~\ref{r:univ}. Its function algebra determines the topology
exactly when the compactification is proper. To identify the class
on the semigroup side, observe that $P$ is a monoid with identity
$\alpha(e)$. Indeed, the left and right translations by $\alpha(e)$
are continuous and agree with the identity on the dense set $\alpha(G)$.
Right topologicity
gives a continuous surjection $p\mapsto\lambda_p$ from $P$ onto
$E(G,P)$, and evaluation at $\alpha(e)$ is its inverse. Hence
$(G,P)$ is tame exactly when $P$ is a tame semigroup, by
Theorem~\ref{t:EnvTame}. Likewise, $(G,P)$ is HNS exactly when
$P$ is an HNS-semigroup, by Lemma~\ref{d:HNS}. In particular, every
proper compactification of the indicated class supplies a
topology-determining subalgebra. In the joint case Theorem~\ref{t:GrRep}
gives a strong Rosenthal representation in (b) and a strong Asplund
representation in (c).

\smallskip
\noindent
(d) holds iff $G$ is second countable and (c) holds.
Condition (e) implies (b).
Indeed, in a Fr\'echet--Urysohn admissible semigroup $P$, every
$a\in P$ is the limit of a sequence $(a_n)$ in $\Lambda(P)$.
For $u\in C(P)$, the continuous functions $u\circ\lambda_{a_n}$
converge pointwise to $u\circ\lambda_a$ by right topologicity.
Lemmas~\ref{l:FrFa}(3) and~\ref{r:fr1}(3) give the fragmentability
of $\lambda_a$. This argument and Lemma~\ref{t:F} also apply to
semigroups without an identity. For the enveloping semigroup identification in the
nonunital case one uses $P^1$ as in Remark~\ref{r:env=crtadm}.

\smallskip
\noindent\emph{Second countable groups.}
Here (b) also implies (e), and in (a) the
target can be chosen both semitopological and metrizable. To prove
these assertions and the sufficiency in (d), start with a proper
compactification $\alpha\colon G\to P$ of type (a), (b) or (c).
Countably many functions from $C(P)$ induce the topology on
$\alpha(G)$. Indeed, each member of a countable base is covered
by basic open sets determined by finitely many functions, and has
a countable subcover. Take these functions and all their left
translates by a countable dense subgroup $D$ of $G$. Evaluation on
these coordinates gives a compact metrizable quotient $q\colon P\to K$
such that $q\alpha$ still embeds $G$. Equality of all coordinates is
a closed $D$-invariant relation and is $G$-invariant by continuity of
each orbit map. Thus $K$ is a $G$-factor. If the original action
is joint, so is the factor action, since $\operatorname{id}_G\times q$
is a quotient map ($q$ is a closed map with compact fibers).

The Ellis compactification $j\colon G\to E(G,K)$ is proper, since
evaluation at $q(\alpha(e))$ recovers $q\alpha$. For a joint action
on $K$ the action on $E(G,K)$ is joint as well, by evaluation at
each coordinate. In (a), $K$ is WAP, so $E(G,K)$ consists of
continuous maps and is semitopological. Restriction to a countable
dense subset of $K$ embeds $E(G,K)$ in a countable product of
copies of $K$. In (b), $K$ is tame, so $E(G,K)$ is Rosenthal compact
and hence Fr\'echet--Urysohn by Theorem~\ref{D-BFT}. In (c), $K$ is
HNS, so $E(G,K)$ is metrizable by Theorem~\ref{t:GMUnew}.
Conversely, a proper metrizable target forces second countability of
$G$ and is HNS by Lemma~\ref{t:F}(3).

\smallskip
\noindent\emph{Two examples.}
The compact group $\{0,1\}^{\omega_1}$ satisfies (a), (b) and (c).
Every proper compactification of this group is a homeomorphism.
Its finite-support elements are dense, but no sequence of them
converges to the all-ones element. Hence both (d) and (e) fail.
For a Polish example, the additive norm group $c_0$ satisfies none
of (a)--(e). Every neighborhood of zero for the topology induced by
$\Tame(c_0)$ meets the unit sphere, although $c_0$ admits a strong
Asplund representation \cite[Theorems~1.1 and~1.2]{Lupini-Tame}.
Every nonempty open subset of a proper semigroup compactification of
$c_0$ even contains a closed copy of $\beta\N$
\cite[Corollary~11.3]{Lupini-Tame}. See also Theorem~\ref{q:c0}.
\end{remark}

\smallskip
\noindent
\textbf{Fr\'echet--Urysohn semigroup compactifications.}
We return to Question~\ref{q:smallSC}(e) (see also
\cite[Query~4.13(e) and Remark~4.14]{GM-survey14}).
Recall that the \emph{tightness}\index[t]{tightness} $t(P)$ is the
least infinite cardinal $\kappa$ such that for every $A\subseteq P$
and $p\in\overline A$ there is a $B\subseteq A$ with $|B|\leq\kappa$
and $p\in\overline B$. For a continuous surjection $f\colon X\to Y$
of compacta we have $t(Y)\leq t(X)$, since
$\overline A=f(\overline{f^{-1}(A)})$ for $A\subseteq Y$.

Every topological group which embeds in a compact space of countable
tightness is metrizable (folklore, see V.V.~Tkachuk
\cite[Proposition~3.6]{Tkachuk09}). Thus (e) implies metrizability.
In view of Remark~\ref{r:smallSC} the remaining problem concerns
nonseparable metrizable groups.

For locally precompact groups metrizability suffices. Indeed, the
Raikov completion $L$ is then locally compact and metrizable.
If $L$ is compact use $L$ itself. Otherwise adjoin a zero at infinity
in its one-point compactification. This gives a semitopological
semigroup since translations of $L$ are homeomorphisms. It is
Fr\'echet--Urysohn also at infinity. A subset of $L$ accumulating
there has noncompact closure, hence contains a sequence without
a cluster point in $L$, which therefore escapes every compact set.

In general even complete metrizability together with Hilbert
representability does not suffice for (e) (Example~\ref{ex:FU-Heisenberg}).
For the following class the obstruction can be expressed in terms
of conjugates of open subgroups.

\begin{thm}\label{t:FU-NA} \AIproofmark[OpenAI Codex]
Let $G$ be a Hausdorff non-archimedean group with finite commutator
subgroup $[G,G]$. The following conditions are equivalent.
\ben
\item\label{it:FU-tight} $G$ admits a proper right topological semigroup
compactification of countable tightness.
\item\label{it:FU-rt} $G$ admits a proper Fr\'echet--Urysohn right
topological semigroup compactification.
\item\label{it:FU-st} $G$ admits a proper Fr\'echet--Urysohn
semitopological semigroup compactification with jointly continuous
$G$-action.
\item\label{it:FU-base} $G$ has a countable local base at $e$ consisting
of open subgroups each having at most countably many conjugates.
\item\label{it:FU-cent} $G$ is metrizable and $[G:C_G(U)]\leq\aleph_0$
for some open subgroup $U$ of $G$, where $C_G(U)$ is its centralizer.
\een
The implication $(\ref{it:FU-base})\Rightarrow(\ref{it:FU-st})$
holds without any restriction on $[G,G]$.
\end{thm}
\begin{proof}
$(\ref{it:FU-tight})\Rightarrow(\ref{it:FU-cent})$.
Let $G\hookrightarrow P$ be as in~(\ref{it:FU-tight}).
Then $G$ is metrizable. Since $G\subseteq\Lambda(P)$, each
$\gamma_g\colon P\to P$, $p\mapsto gpg^{-1}$, $g\in G$, is continuous.

Choose pairwise disjoint closed nbds $W_c$ in $P$ of the elements
$c\in C:=[G,G]$. Since $C$ is finite, $C_G(C)$ is open. Take an open
subgroup $U\subseteq C_G(C)$ such that $cU\subseteq W_c$ for all
$c\in C$. For $g\in G$ put $\varphi_g(u)=[g,u]=gug^{-1}u^{-1}$,
$u\in U$. Since $U$ centralizes $C$, we have
$[g,uv]=[g,u]u[g,v]u^{-1}=[g,u][g,v]$ for $u,v\in U$.
Moreover, $\gamma_g(u)\in W_{\varphi_g(u)}$. Hence $\varphi_g$
extends continuously to $\overline U^{\,P}$ by assigning to $p$ the
unique $c$ with $\gamma_g(p)\in W_c$.

Thus the closure $K$ of the image of the diagonal homomorphism
$U\to C^G$, $u\mapsto(\varphi_g(u))_{g\in G}$, is a compact group
and a continuous image of $\overline U^{\,P}$. Hence $K$ has
countable tightness and is metrizable. It has only countably many
clopen sets (each is a finite union of basic open sets from a fixed
countable base). Thus there are only countably many distinct coordinate
projections $K\to C$. Now $\varphi_g=\varphi_h$ iff $h^{-1}g\in C_G(U)$.

$(\ref{it:FU-cent})\Rightarrow(\ref{it:FU-base})$.
Take a countable local base of open subgroups contained in $U$.
Each is normalized by $C_G(U)$.

$(\ref{it:FU-base})\Rightarrow(\ref{it:FU-st})$.
Enlarging the base $\mathcal B$ by all conjugates, we may assume
that it is invariant under conjugation. Let $G$ act by left
translations on the discrete sum $X=\coprod_{H\in\mathcal B}G/H$
and fix $\infty$ in its one-point compactification
$X^*=X\cup\{\infty\}$ (adjoin an isolated point if $X$ is finite).
The action is continuous (at $\infty$ use
the pointwise stabilizers of finite sets). The Ellis compactification
$G\to E=E(G,X^*)$ is proper since the stabilizers of the points
$H\in G/H$ form a local base. The induced $G$-action on $E$ is
jointly continuous by evaluation at each point of $X^*$.
Every $p\in E$ fixes $\infty$ and is one-to-one on $p^{-1}(X)$,
hence is continuous at $\infty$. Thus $E$ is semitopological
(G.B.~Sorin \cite[Theorem~1]{SorinCirc26}). For full symmetric
groups see \cite[Claim~12.1]{GM-NewAlg08} and K.L.~Kozlov and
B.V.~Sorin \cite[Theorem~3.4]{KozlovSorinEllis}. See also
K.L.~Kozlov and A.G.~Leiderman \cite[Remark~4.5]{KozlovLeiderman26}.

The point is that the countably many values $p(H)$ determine $p$.
Indeed, for $xH\in G/H$ put $J=xHx^{-1}\in\mathcal B$. The
bijection $aJ\mapsto axH$ of $G/J$ onto $G/H$ extends by fixing
$\infty$ to a homeomorphism of their one-point compactifications.
It sends $p(J)$ to $p(xH)$, as is clear first for $p\in G$ and
then by density. Thus $E$ embeds in $(X^*)^{\mathcal B}$.
This product is Fr\'echet--Urysohn. Indeed, given $y\in\overline A$,
choose $a_n\in A$ successively, imposing the following conditions on
the first $n$ coordinates. If $y(k)\in X$, take $a_n(k)=y(k)$.
If $y(k)=\infty$, avoid the finite set
$\{a_j(k):j<n\}\cap X$. Then $a_n\to y$.

Finally, $(\ref{it:FU-st})\Rightarrow(\ref{it:FU-rt})
\Rightarrow(\ref{it:FU-tight})$ is clear.
\end{proof}

\begin{cor}\label{c:FU-central} \AIproofmark[OpenAI Codex]
Let $q\colon G\to A$ be a quotient homomorphism of Hausdorff
topological groups with finite central kernel $C$, where $A$ is
abelian, metrizable and non-archimedean. Put
$\omega(q(g),q(h))=[g,h]$. Then condition (e) of
Question~\ref{q:smallSC} holds for $G$ iff for some open subgroup
$B\leq A$ the family $\{\omega(a,\cdot)|_B:a\in A\}$ is at most countable.
\end{cor}
\begin{proof}
Centrality makes $\omega\colon A\times A\to C$ a well-defined
continuous biadditive map (cf.~\cite[\S2.2]{BonattoDikranjan19}).
Take an arbitrarily small symmetric open nbd $W$ of $e$ in $G$
with $W^3\cap C=\{e\}$ and an open subgroup $B\subseteq q(W)$.
Then $U=W\cap q^{-1}(B)$ maps homeomorphically onto $B$.
It is a subgroup. Indeed, for $u,v\in U$ choose $w\in U$ with
$q(w)=q(uv)$. Then $uvw^{-1}\in W^3\cap C$. Thus $G$ is
non-archimedean and metrizable. For every open subgroup $U$ of $G$
the number of distinct maps $\omega(a,\cdot)|_{q(U)}$ is
$[G:C_G(U)]$. Conversely, for any open $B\leq A$ take
$U=q^{-1}(B)$. Apply Theorem~\ref{t:FU-NA}, since $[G,G]\subseteq C$.
\end{proof}

\begin{example}\label{ex:FU-Heisenberg} \AIproofmark[OpenAI Codex]
For every uncountable cardinal $\kappa$ there is a completely
metrizable non-archimedean group $G$ with $Z(G)=[G,G]\simeq\Z/2\Z$.
It is Hilbert representable, yet $t(P)\geq\kappa$ for \emph{every}
proper right topological semigroup compactification $G\hookrightarrow P$.
\end{example}
\begin{proof}
Fix a set $I$ of cardinality $\kappa$. Let $L=\bigoplus_{i\in I}\mathbb F_2$
be discrete and put $V=L^{\N}$ with the product topology. Give the
linear span $D$ of the functionals $d_{n,i}(x)=x_n(i)$ on $V$ the
discrete topology.
Take the generalized Heisenberg group\index[t]{generalized Heisenberg group}
of the evaluation pairing (see \cite[\S2.2]{MS1}), i.e.,
$G=\mathbb F_2\times V\times D$ with the product topology and
\[
 (a,x,d)(b,y,f)=(a+b+d(y),x+y,d+f).
\]
The pairing is continuous and separates points on both sides.
The commutator is $(d(y)+f(x),0,0)$, so $Z(G)=[G,G]=\{e,z\}$,
where $z=(1,0,0)$. Clearly $G$ is completely metrizable and the
open subgroups $U_m=\{(0,x,0):x_k=0\text{ for }k\leq m\}$ form a local
base. The direct sum of the continuous permutation representations on
$\ell_2(G/U_m)$ is a topological embedding into the unitary group
since the coefficient of $\delta_{U_m}$ is $\mathbf 1_{U_m}$.

Choose disjoint closed nbds $W_0,W_1$ of $e,z$ in $P$ and $m$
with $U_m\subseteq W_0$, $zU_m\subseteq W_1$. Fix $n>m$.
For finite $F\subseteq I$ put $u_F=(0,x_F,0)$, where $x_F$ is zero
except at $n$ and $(x_F)_n=\mathbf 1_F$. Conjugation by
$s_i=(0,0,d_{n,i})$ sends $u_F$ to $zu_F\in W_1$ if $i\in F$
and fixes $u_F\in W_0$ otherwise. Hence on the closure in $P$ of
all these $u_F$ the rule
\[
 p\longmapsto(\varepsilon_i(p))_{i\in I},\qquad
 \varepsilon_i(p)=j\quad\text{if }s_i p s_i^{-1}\in W_j
 \quad(j=0,1)
\]
defines a continuous map onto $\{0,1\}^I$. Indeed, each conjugation
is continuous on $P$ and the image contains all finite-support
points. These are dense. Any family of fewer than $\kappa$ such
points has a common zero coordinate, so its closure misses the
constant $1$.
Thus $t(P)\geq t(\{0,1\}^I)\geq\kappa$.
\end{proof}

\begin{cor}\label{c:FU-extension} \AIproofmark[OpenAI Codex]
Even among completely metrizable non-archimedean groups, a central
extension\index[t]{central extension} with kernel of order two need
not preserve the existence of a proper right topological semigroup
compactification which is Fr\'echet--Urysohn or, more generally,
of countable tightness.
\end{cor}
\begin{proof}
In Example~\ref{ex:FU-Heisenberg}, $G/Z(G)\simeq V\times D$ is
abelian and has a countable local base of open subgroups. Hence
Theorem~\ref{t:FU-NA} gives even a proper Fr\'echet--Urysohn
semitopological semigroup compactification of the quotient.
\end{proof}

For the related question of describing the universal almost periodic
and weakly almost periodic compactifications of group extensions see
H.D.~Junghenn and P.~Milnes \cite{JunghennMilnes02}.

\section{Classes of Banach spaces and fragmentability}
\label{s:BanSpFragm}

We recall the definitions of three important classes of Banach spaces: Asplund, Rosenthal and PCP. Each of them can be characterized in terms of fragmentability.

\sk \sk
{\bf Asplund Banach spaces}
\sk

Recall that a Banach space $V$ is an  {\it Asplund space}\index{Asplund space}\index{Banach space!Asplund} if the dual of every
separable Banach subspace is separable. Therefore, every reflexive space is Asplund. The spaces of the type $c_0(\Gamma)$ are Asplund.

The equivalence of the first three conditions in the following fact is classical
\cite{NP,Nam}.

\begin{fact} \label{f:Asp} %
	Let $V$ be a Banach space. The following conditions are
	equivalent:
	\ben
	\item $V$ is an Asplund space.
	\item $V^*$ has the Radon-Nikod\'ym property.
	\item
	Every bounded subset $A$ of the dual $V^*$ is (weak${}^*$,norm)-fragmented.
	\item $B$ %
	is a fragmented family of real valued maps on the weak-star compactum $B^*$.
	\item Every bounded subset $F$ of $V$ is an Asplund subset.
	\een
\end{fact}

For (3) $\Leftrightarrow$ (4), observe that the supremum pseudometric
induced by the evaluations from $B=B_V$ on $B^*=B_{V^*}$ is precisely
the norm distance,
\[
 \sup_{v\in B}|x^*(v)-y^*(v)|=\|x^*-y^*\|.
\]
Every bounded subset of $V^*$ lies in a scalar multiple of $B^*$.
Likewise, every bounded $F\subset V$ lies in a scalar multiple of $B$,
so (4) implies (5) by Definition~\ref{d:AspSubsetInBan}. Taking $F=B$
gives the converse.

\begin{exer}\label{ex:light-c0}
Let $V=c_0$ and $X=\{0\}\cup\{e_n:n\geq1\}\subset V^*=\ell_1$,
where $e_n$ are the unit vectors. Show that
\ben
\item $X$ is weak-star compact and weak-star-to-norm fragmented.
\item $X$ is a light subset of $\ell_1$.
\item $X$ is not weak-star light in $V^*$ (Definition~\ref{d:light}).
\item The natural action of the discrete group of finitely supported
permutations of $\N$ on $(X,w^*)$ is not equicontinuous.
\een
\end{exer}

Let $(X,\tau)$ be a topological space and $d$ be a metric on the set $X$, not necessarily related to the topology $\tau$.
Recall that $d$ is \emph{lower semicontinuous} if
$\{(x,y)\in X^2:d(x,y)\leq r\}$ is closed in $X\times X$ for every $r>0$.

Following I. Ben Yaacov \cite{BenTopom}, we call $(X,\tau,d)$ a
\emph{topometric space} if $d$ is lower semicontinuous and its metric
topology contains $\tau$. Compactness refers to $(X,\tau)$.

Every weak-star compact subset of a Banach dual is a compact topometric
space for the dual norm, and its norm diameter is finite by the uniform
boundedness principle. Conversely, if $(K,\tau)$ is compact Hausdorff
and $d$ is a \emph{bounded} lower semicontinuous metric on $K$, then
$K$ embeds homeomorphically into a dual space with its weak-star topology
so that the norm distance on the image is exactly $d$
\cite[Theorem~2.1]{JNR90}. See also \cite[Theorem~2.3]{Raja24} and
Section~\ref{s:Topom}. Example~\ref{ex:NotBounded} shows that a compact
topometric space can have unbounded metric.

\begin{fact} \label{f:Nam-LowSem1}
	(Namioka \cite{Nam}) A compact Hausdorff space is RN compact (i.e.,
	Asplund representable) if and only if it is fragmented by a lower
	semicontinuous metric.
\end{fact}

In this characterization one may always take the fragmenting metric
to be bounded, since replacing $d$ by $\min\{d,1\}$ preserves lower
semicontinuity and fragmentability.

\sk
{\bf Banach spaces with PCP}
\sk

A Banach space $V$ is said to have the \emph{point of continuity property} (PCP for short)\index{Banach space!PCP} if
every nonempty bounded weakly closed subset $C\subset V$ admits a point of
continuity of the identity map $(C,\mathrm{weak})\to(C,\mathrm{norm})$
(see Edgar and Wheeler \cite{EW} and Jayne and Rogers \cite{JR}).
Every Banach space with RNP has PCP.
In particular, this is true for the duals of Asplund spaces and for reflexive spaces.
Bourgain and Rosenthal constructed a separable Banach space with PCP
which fails RNP \cite{Bourgain-Rosenthal80}. See also \cite[Section~6, example~(6)]{EW}.

\begin{thm} \label{f:BanPCP} (Jayne and Rogers \cite[pp.~55--56]{JR})
	Let $V$ be a Banach space. The following conditions are
	equivalent:
	\ben
	\item
	$V$ has PCP.
	\item
	Every bounded subset $A \subset V$ is $(weak,norm)$-fragmented.
	\een
\end{thm}

\sk \sk
{\bf Tame families of functions and Banach spaces not containing $l_1$}
\sk

\begin{defin}\label{d:ind}
A sequence $(f_n)$ of real valued functions on a set $X$ is
\emph{independent}\index[t]{independent sequence} if there exist $a<b$ such that
	$$
	\bigcap_{n \in P} f_n^{-1}(-\infty,a) \cap  \bigcap_{n \in M} f_n^{-1}(b,\infty) \neq \emptyset
	$$
	for all finite disjoint subsets $P,M$ of $\N$. For a finite family
	we use the same condition with $P,M$ contained in its index set.
\end{defin}

Every subsequence of an independent sequence is independent
\cite[Definition~2.8]{GM-Event-tame16}. No uniform bound is required.
For example, on $\{0,1\}^{\N}$ the functions $n\pi_n$, $n\geq1$,
are independent, although no infinite subsequence is uniformly bounded.

\begin{defin} \label{d:tameF}
	A family $F$ of real valued functions on a set $X$ is \emph{tame}\index[t]{tame family}
	if it contains no independent sequence in the sense of Definition~\ref{d:ind}.
\end{defin}

\begin{ex} \label{ex:tame} \
	\ben
	\item 	Let $(X,\leq)$ be a linearly ordered set. Then any family $F$ of order preserving real functions is tame. Moreover there is no independent pair of functions in $F$.
	\item ((DLP) $\Rightarrow$ Tame)
	Let $F$ be a bounded family of real valued (not necessarily, continuous) functions on a set $X$ such that $F$ has DLP. Then $F$ is tame.
	\item
	The family $\Homeo_+ [0,1]$, of all order preserving autohomeomorphisms of $[0,1]$,
	is tame (but not with DLP on $[0,1]$).
	\item
	The sequence of projections on the Cantor cube $\{\pi_m \colon \{0,1\}^{\N} \to \{0,1\}\}_{m \in \N}$
	and the sequence of Rademacher functions
	$r_n\colon [0,1]\to\R$, $r_n(x):=\sgn(\sin(2^n\pi x))$, $n\geq1$,
	both are independent (hence, nontame).
	\een
\end{ex}
\begin{proof}
(1) Independence would give $x,y$ with $f_1(x)<f_1(y)$ and
$f_2(x)>f_2(y)$. Monotonicity would give both $x<y$ and $y<x$.

	(2) Give $X$ the discrete topology and extend each $f\in F$ to
	$\widehat f\in C(\beta X)$. The extensions form a uniformly bounded
	family with DLP on the dense subset $X$. By Fact~\ref{f:GrothDLP}(1)
	(see also \cite[Appendix~A4]{BJM}) this family is relatively weakly
	compact in $C(\beta X)$. The weak closure is pointwise compact,
	so every pointwise limit of the extensions belongs to $C(\beta X)$. By Theorem~\ref{f:sub-fr}
	the extensions are tame on $\beta X$, and their restrictions are tame on $X$.

(3) Apply (1). The failure of the DLP is already witnessed by
the powers $x\mapsto x^n$ (Exercise~\ref{ex:powers-fragments}).

	(4) The coordinate projections realize each finite zero--one pattern.
	For the Rademacher functions $r_1,\ldots,r_k$, the $2^k$ open dyadic
	intervals of length $2^{-k}$ realize all $2^k$ sign patterns
	(cf.~\cite{Dulst}).
\end{proof}

\begin{defin}\label{d:l1}
	Let $f_n \colon X \to \R$ be a uniformly bounded sequence of functions on a \emph{set} $X$. Following Rosenthal we say that this sequence is an \emph{$l_1$-sequence} on $X$ if there exists a real constant $a >0$
	such that for all $n \in \N$ and choices of real scalars $c_1, \dots, c_n$ we have
	$$
	a\sum_{i=1}^n|c_i|\leq\left\|\sum_{i=1}^n c_if_i\right\|_\infty.
	$$
\end{defin}

For every $l_1$-sequence $f_n$ the closed linear span in $l_{\infty}(X)$
is linearly homeomorphic to the Banach space $l_1$.
In fact, in this case the map $l_1 \to l_{\infty}(X), \ (c_n) \to \sum_{n \in \N} c_nf_n$ is a linear homeomorphic embedding.

\begin{ex} \label{exa:IndIsl1}
	Every uniformly bounded independent sequence of real valued functions
	on a set $X$ is an $l_1$-sequence \cite[Proposition~4]{Ros74}.
\end{ex}
\begin{proof}
Let $a<b$ witness independence and fix real scalars $c_1,\ldots,c_m$.
Choose $x\in X$ with $f_i(x)>b$ for $c_i>0$ and $f_i(x)<a$ for $c_i<0$.
Choose $y\in X$ with the two patterns interchanged. For
$g=\sum_{i=1}^m c_i f_i$ this gives
\[
 2\|g\|_\infty\ \geq\ g(x)-g(y)\ \geq\ (b-a)\sum_{i=1}^m|c_i|.
\]
This is the lower estimate in Definition~\ref{d:l1}.
\end{proof}

\begin{defin} \label{d:Ros-F} \cite[Definition~4.2]{GM-rose12}
	Let $X$ be a topological space. We say that a subset $F\subset
	C(X)$ is a \emph{Rosenthal family}
	(for $X$) if $F$ is norm bounded and
	the pointwise closure ${\cls_p}(F)$ of $F$ in $\R^X$ consists of fragmented maps,
	that is,
	${\cls_p}(F) \subset {\mathcal F}(X).$
\end{defin}

The following theorem combines results of Rosenthal \cite{Ros74},
Talagrand \cite[Theorem~14.1.7]{Tal} and van Dulst \cite{Dulst}.
For eventual fragmentability see \cite[Proposition~4.6]{GM-rose12}.
All five conditions appear together in \cite[Theorem~2.4]{GM-MoreTame18}.

\begin{thm} \label{f:sub-fr}
	Let $X$ be a compact space and $F \subset C(X)$ a bounded subset.
	The following conditions are equivalent:
	\begin{enumerate}
		\item  $F$ is a tame family. %
		\item
		$F$ contains no sequence equivalent to the unit vector basis of $l_1$.
		\item
		Each sequence in $F$ has a pointwise convergent subsequence in $\R^X$.
		\item
		$F$ is a Rosenthal family for $X$.
		\item $F$ is an eventually fragmented family.
	\end{enumerate}
\end{thm}

The equivalence of all five conditions in Theorem~\ref{f:sub-fr} can fail
on a noncompact Polish space (Remark~\ref{r:vanDulstPolish}).

Example~\ref{exa:IndIsl1} and the following converse give
(1) $\Leftrightarrow$ (2) of Theorem~\ref{f:sub-fr} for uniformly
bounded families on an arbitrary set.

  \begin{thm} \label{t:IndSubsequence}
  	Let $X$ be an arbitrary set and let $(f_n)_{n \in \N}$
  	be a uniformly bounded $\ell_1$-sequence in $\ell_{\infty}(X)$. Then $(f_n)$ contains an independent subsequence.
  \end{thm}

\begin{proof}
Give $X$ the discrete topology. The extension $f\mapsto\widehat f$ to
$\beta X$ is a linear isometry of $\ell_\infty(X)$ onto $C(\beta X)$,
so $(\widehat f_n)$ is an $\ell_1$-sequence. By the compact case of
\cite[Theorem~3.11]{Dulst} (see also Theorem~\ref{f:sub-fr}), its range
contains an independent sequence. Independence is invariant under
reordering, so we can write these functions as $(\widehat f_{n_k})$
with $n_1<n_2<\cdots$. Each finite pattern for the witnessing thresholds
defines a nonempty open subset of $\beta X$, which therefore meets $X$.
Thus $(f_{n_k})$ is independent on $X$ \cite[Lemma~6.4(3)]{GM-MoreTame18}.
\end{proof}

See also Glasner \cite[Lemma~9]{Glasner-new}.

\begin{cor}\label{c:tame-selection}
On any set $X$, every sequence in a uniformly bounded tame family
of real functions has a pointwise convergent subsequence.
The same conclusion holds for a family $F$ of maps into a compact
metric space $(M,d)$ if $\{d(f(\cdot),z):f\in F\}$ is tame for
each $z$ in a countable dense subset of $M$.
\end{cor}
\begin{proof}
By Rosenthal's $\ell_1$-theorem \cite{Ros74} and
Theorem~\ref{t:IndSubsequence}, the sequence has a weakly Cauchy
subsequence in $\ell_\infty(X)$. Evaluate at each $x\in X$.
For the second assertion take a diagonal subsequence along which
all the indicated distance functions converge pointwise. These
coordinates embed $M$ as a closed subspace of a countable product
of real lines, giving the desired convergence in $M$.
\end{proof}

\begin{exer}\label{ex:powers-fragments}
On $[0,1]$ consider $F=\{x\mapsto x^n:n\geq1\}$ and
$H=\Homeo_+[0,1]$. Show that
\ben
\item $F$ is fragmented but fails the DLP.
\item $H$ is eventually fragmented but is not fragmented.
\item $\rho_H$ induces the discrete topology on $(0,1)$.
\een
\end{exer}

\begin{ex} \label{ex:WrongConverse}
	The passage to a subsequence in Theorem~\ref{t:IndSubsequence} is
	essential even for continuous functions on a compact metrizable space.
	Let $X=\{-1,1\}^{\mathbb N}$,
	and, for \(x=(x_n)_{n\in\mathbb N}\in X\), define
	$$
	f_n \colon X \to \{-1,0,1\} \ \ \
	f_n(x)=\frac{x_n+(-1)^n}{2}.
	$$
	Then \(f_{2k}(X)=\{0,1\}\), while
	\(f_{2k-1}(X)=\{-1,0\}\), and \(\|f_n\|_\infty=1\).
	For arbitrary scalars \(c_1,\ldots,c_m\), put
	$
	C=\sum_{n=1}^m(-1)^nc_n.
	$
	Since the coordinates \(x_1,\ldots,x_m\) can be chosen independently,
	\[
	\begin{split}
		\left\|\sum_{n=1}^m c_nf_n\right\|_\infty
		=
		\frac12\sup_{x\in X}
		\left|C+\sum_{n=1}^m c_nx_n\right|
		=
		\frac12\left(
		|C|+\sum_{n=1}^m|c_n|
		\right).
	\end{split}
	\]
	Consequently,
	\[
	\frac12\sum_{n=1}^m|c_n|
	\leq
	\left\|\sum_{n=1}^m c_nf_n\right\|_\infty
	\leq
	\sum_{n=1}^m|c_n|,
	\]
	and hence \((f_n)\) is an \(\ell_1\)-sequence.

	On the other hand, \((f_n)\) is not independent. Indeed, if
	\(a<b\) witnessed independence, then the singleton conditions for
	an even index would imply \(a>0\), and for an odd index
	would imply \(b<0\), contradicting \(a<b\).

	Notice that each of the subsequences \((f_{2k})_{k\in\mathbb N}\)
	and \((f_{2k-1})_{k\in\mathbb N}\) is independent.
\end{ex}

\begin{remark}\label{r:vanDulstPolish}
Let $T$ be Polish and $Z\subset C(T)$ uniformly bounded. We use here
the numbering of van Dulst \cite[Theorem~3.11, pp.~39--40]{Dulst}.
Conditions (i) and (ii) exclude an $\ell_1$-sequence and an independent
sequence in $Z$, respectively. Condition (iii) says that every sequence
in $Z$ has a pointwise convergent subsequence, and (iv) means that $Z$
is relatively compact in $\B_1(T)$ for the topology of pointwise
convergence. With this numbering the implications are
\[
 \mathrm{(i)}\Leftrightarrow\mathrm{(ii)}
 \;\Longrightarrow\;
 \mathrm{(iii)}\Leftrightarrow\mathrm{(iv)}\Leftrightarrow\mathrm{(v)}
 \Leftrightarrow\mathrm{(vi)}\Leftrightarrow\mathrm{(vii)}\Leftrightarrow\mathrm{(viii)}.
\]
The proof of \cite[Theorem~3.11, pp.~39--40]{Dulst} gives (ii) $\Rightarrow$ (viii), the
equivalence of (iv)--(viii), and (viii) $\Rightarrow$ (iii).
For (i) $\Leftrightarrow$ (ii) apply Rosenthal's estimate
\cite[Proposition~4]{Ros74} and Theorem~\ref{t:IndSubsequence}.
For (iii) $\Rightarrow$ (iv), the pointwise limit of a sequence in
$Z$ belongs to $\B_1(T)$ by Fact~\ref{l:Baire1}(1). Hence (iii) gives
relative countable compactness in $\B_1(T)$. This space is angelic
by \cite[Theorem~3.13]{Dulst}, so $Z$ is relatively compact there.

The converse (iii) $\Rightarrow$ (ii) in the printed statement fails
even on a countable discrete space. Take $T=[\N]^{<\omega}$, the set
of finite subsets of $\N$, with the discrete topology, and put
$f_n(A)=\ch_A(n)$. For each $A\in T$ we have
$f_n(A)\to0$. Every sequence in $Z=\{f_n:n\in\N\}$ has a constant
subsequence or a subsequence with distinct indices, which converges
pointwise to zero. Yet $(f_n)$ is independent. For disjoint finite
$P,M\subset\N$, the point $A=M$ gives $f_n(A)=0$ on $P$ and
$f_n(A)=1$ on $M$. One may take $a=1/3$ and $b=2/3$.
In the compact case van Dulst proves (iii) $\Rightarrow$ (i), so
all eight conditions are equivalent.
\end{remark}

\sk
{\bf Banach spaces not containing $l_1$}
\sk

\sk
Rosenthal's dichotomy theorem \cite{Ros74}\index{Theorem!Rosenthal's dichotomy} asserts that every bounded
sequence in a Banach space either has a weak Cauchy subsequence or
a subsequence equivalent to the unit vector basis of $l_1$ (an
$l_1$-\emph{sequence}).
Consequently a Banach space $V$ does not contain an
$l_1$-sequence if and only if every bounded sequence
in $V$ has a weak-Cauchy subsequence.
\begin{defin}\label{d:Rosenthal-space}
	A Banach space $V$ is said to be \emph{Rosenthal}\index{Rosenthal space}\index{Banach space!Rosenthal}\index{Banach space!not containing $l_1$}
	if it does not contain an isomorphic copy of $l_1$.
\end{defin}

Every Asplund space is Rosenthal (because $l_1^*= l_{\infty}$ is nonseparable).

We will also need some characterizations of Rosenthal spaces.

\begin{thm} \label{f:RosFr}
	Let $V$ be a Banach space. The following conditions are
	equivalent:
	\begin{enumerate}
		\item
		$V$ is a Rosenthal Banach space.
		\item \emph{(E. Saab and P. Saab \cite[Theorem~3]{SS})}
		Each $x^{**} \in V^{**}$ is a fragmented map when restricted to the
		weak${}^*$ compact ball $B^*$. Equivalently, $B^{**} \subset \F(B^*)$.
		\item $B$ is a tame subset in $V$.
	\item $B$ is an eventually fragmented family of maps on $B^{*}$.
		\item \emph{(Haydon \cite{Hay})} For every weak$^*$ compact subset $Y \subset V^*$ the weak$^*$
		and norm closures of the convex hull $co(Y)$ in $V^*$ coincide:
		${\cls}_{w^*}(co(Y))={\cls}_{norm}(co(Y))$.
	\end{enumerate}
\end{thm}

Saab and Saab state (2) in terms of the point of continuity property.
On the weak-star compact ball $B^*$ this is equivalent to
fragmentability by Lemma~\ref{Baire-1}(1). Conditions (3) and (4)
agree by Definition~\ref{d:AspSubsetInBan}. Under the isometric
evaluation embedding $V\hookrightarrow C(B^*)$, the ball $B$ contains
an $\ell_1$-sequence exactly when $V$ contains an isomorphic copy of
$\ell_1$. Applying Theorem~\ref{f:sub-fr} to the image of $B$ gives
(1) $\Leftrightarrow$ (4).

\sk
\section{More properties of fragmented families}

By Theorem~\ref{t:countDetermined}, fragmentability of a bounded
family of continuous maps on a compact space is countably determined.
We apply this criterion first to real functions.

\begin{defin} \label{d:AspSet}
	\cite{Fa,Me-FRepres03}
	Let $K$ be a compact space and $F\subset C(K)$ a norm bounded family. Then $F$ is said to be an
	\emph{Asplund family for}\index[t]{Asplund family} $K$ if for every countable (equivalently, norm separable) subfamily $A$ of $F$
	the pseudometric space $(K,\rho_A)$ is separable,
	where
	$$
	\rho_A(x_1,x_2):=\sup_{f\in A}|f(x_1)-f(x_2)|,\qquad x_1,x_2\in K.
	$$
	Indeed, if $D$ is norm dense in $A$, then $\rho_D=\rho_A$.
\end{defin}

\begin{cor} \label{c:AspSet}
	Let $K$ be a compact space and $F \subset C(K)$ a norm bounded family of continuous real valued functions on $K$. Then $F$ is a fragmented family for $K$ if and only if $F$ is an Asplund family for $K$ if and only if $F$ is an Asplund subset in the Banach space $C(K)$.
\end{cor}
\begin{proof}
The first equivalence follows from Theorem~\ref{t:countDetermined} and
Definition~\ref{d:AspSet}. For the second, apply
Proposition~\ref{p:from X to B*}(1) below and Definition~\ref{d:AspSubsetInBan}.
\end{proof}

\begin{thm} \label{c:countDetermined2}
	Let $F=\{f_i\colon  X \to Y\}_{i \in I}$ be a family of continuous maps
	from a compact (not necessarily metrizable) space $(X,\tau)$ into a uniform space $(Y,\mu)$.
	Then $F$ is fragmented if and only if every countable subfamily $A \subset F$ is fragmented.
\end{thm}
\begin{proof}
The forward implication follows by restriction to a subfamily. Conversely,
suppose every countable subfamily is fragmented and fix an entourage $U\in\mu$.
Choose a bounded uniformly continuous pseudometric $d$ on $Y$ and an $\eps>0$
such that $\{(y,z):d(y,z)<\eps\}\subset U$.
Every countable subfamily is fragmented as a family of maps into $(Y,d)$.
By Theorem~\ref{t:countDetermined} the same holds for $F$. Thus every nonempty
subset of $X$ has a nonempty relatively open piece whose image under each
member of $F$ is $U$-small. This proves the assertion for every $U\in\mu$.
See also \cite[Theorem~2.9, arXiv version]{GM-MoreTame18}.
\end{proof}

\sk
\subsection{The natural affine extension map
	\texorpdfstring{$T\colon b\B^l_1(X)\to b\B^l_1(B^*)$}{T}}

\begin{defin} \label{d:Baire}
For real functions on $X$ write $\B_1(X)$ for the Baire~$1$
class of Section~\ref{s:fr-baire} and $\B_1^l(X)$ for all pointwise
limits of sequences in $C(X)$. The prefix $b$ denotes the bounded
members of either class.
\end{defin}

By Fact~\ref{l:Baire1}(1), $\B_1^l(X)\subseteq\B_1(X)$.
For compact $X$ equality holds. Indeed, for $f\in\B_1(X)$ write
each of $\{f<r\}$ and $\{f>r\}$, $r\in\Q$, as a countable union
of closed sets. Enumerate the resulting conditions on a function
$g$ ($g<r$ or $g>r$ on the corresponding closed set).
There is a continuous $g_n$ satisfying the first $n$ conditions.
At each $x$ the constant $f(x)$ satisfies them on a neighborhood
missing all the corresponding closed sets not containing $x$.
Take a partition of unity subordinate to a finite subcover and
average these constants. Thus $g_n\to f$ pointwise.

If $X$ is hereditarily Baire, $\B_1(X)\subseteq\F(X)$. Indeed,
for $\eps>0$ cover $\R$ by countably many open intervals of length
$<\eps$. Their preimages are countable unions of closed sets. On
each nonempty closed $A\subseteq X$ one of these closed sets has
nonempty relative interior in $A$. For Polish $X$ all three classes coincide
by Fact~\ref{l:Baire1}(2) and Lemma~\ref{Baire-1}(2).

The inclusion $\B_1(X)\subseteq\F(X)$ can be strict even for compact
$X$. Take the one-point compactification $X=D\cup\{\infty\}$ of an
uncountable discrete space $D$. Since $X$ is scattered, $\ch_D$ is
fragmented by Exercise~\ref{exe:scattered-uniformity}. But
$D=\ch_D^{-1}((1/2,2))$ is not $F_\sigma$, since every closed
subset of $X$ contained in $D$ is finite.

Let $X$ be a compact space and $B^*=B_{C(X)^*}$ with its weak$^*$ topology.
We identify $x\in X$ with the point mass $\delta_x\in B^*$.
In the notation of \cite[1A(j) and Lemma~1C]{BFT},
$\F(X)=B_r^{\S}(X)$. Every $f\in\F(X)$ is measurable for every Radon
measure on $X$ by \cite[Proposition~1F]{BFT}. For $f\in b\B^l_1(X)$ define
\[
 (Tf)(\mu)=\int_X f\,d\mu,\qquad \mu\in B^*.
\]
For $h\in C(X)$ this is the canonical isometric inclusion
$i\colon C(X)\hookrightarrow C(B^*)$, given by $i(h)(\mu)=\lan h,\mu\ran$.

Choose $h_n\in C(X)$ converging pointwise to $f$. Clipping each $h_n$ to
the interval $[-\|f\|_\infty,\|f\|_\infty]$ preserves pointwise convergence.
Dominated convergence with respect to $|\mu|$ gives
$i(h_n)(\mu)\to (Tf)(\mu)$ for each $\mu\in B^*$. Thus $Tf\in b\B^l_1(B^*)$.
Moreover, $\|Tf\|_\infty\leq\|f\|_\infty$ and $(Tf)(\delta_x)=f(x)$ for
every $x\in X$, so $T\colon b\B^l_1(X)\to b\B^l_1(B^*)$ is a linear isometry.

\begin{remark} \label{r:functionals} %
	The same integral over all $\mu\in C(X)^*$ defines a bounded linear
	functional on $C(X)^*$, so we identify $Tf$ with an element of $C(X)^{**}$.
	Since every $\mu\in C(X)^*$ is a scalar multiple of a member of $B^*$,
	the pointwise topology on $T(b\B^l_1(X))\subset\R^{B^*}$ agrees
	with the weak$^*$ topology inherited from $C(X)^{**}$.
\end{remark}

\begin{lem}\label{l:seq-cont}
On every uniformly bounded subset of $b\B^l_1(X)$ the map $T$ is
sequentially continuous for the pointwise topologies and has
uniformly bounded image.
\end{lem}
\begin{proof}
For $f_n\to f$ pointwise with a common bound, apply dominated
convergence for each $|\mu|$, $\mu\in B^*$. Recall that $T$ is isometric.
\end{proof}

\begin{exer}\label{ex:sequential-evaluation}
Let $X=[0,1]$ and give $B_{C(X)}$ and $B_{C(B^*)}$ their pointwise
topologies. Show that $T\colon B_{C(X)}\to B_{C(B^*)}$ is
sequentially continuous but discontinuous at zero.
\end{exer}

\begin{prop}\label{p:B-star}
Let $X$ be compact, $F\subset C(X)$ uniformly bounded and
$L=\cls_p(F)$. Suppose that $(X,\rho_F)$ is separable, in particular
if $F$ is countable and fragmented. Then
\ben
\item $L$ is a compact metrizable subset of $b\B_1^l(X)$.
\item $T$ induces a homeomorphism of $L$ onto
$\cls_p(T(F))\subset b\B_1^l(B^*)\cap C(X)^{**}$.
\een
\end{prop}
\begin{proof}
In the special case apply Theorem~\ref{t:countDetermined}.
By Theorem~\ref{NamiokaDuality1}, $L$ is compact metrizable.
Thus its members are limits of sequences in $F$, and sequential
continuity of $T|_L$ (Lemma~\ref{l:seq-cont}) gives continuity.
Now $T|_L$ is injective and $T(F)$ is dense in its compact image.
\end{proof}

\begin{prop} \label{p:from X to B*}
	Let $X$ be a compact space and $F\subset C(X)$ a norm bounded family.
	The following assertions hold, where $F$ acts on $B^*$ by evaluation.
	\ben
	\item
	$F$ is a fragmented family for $X$ iff $F$ is a fragmented family for $B^*$
	(iff $F$ is an Asplund subset in the Banach space $C(X)$).
	\item $F$ is an eventually fragmented family for $X$ iff $F$ is an eventually fragmented family for $B^*$ (iff $F$ is a tame subset in the Banach space $C(X)$).

	\een
\end{prop}
\begin{proof}
	(1) Assume that $F$ is fragmented on $X$. For every countable
	$A\subset F$, Proposition~\ref{p:B-star} shows that
	${\cls}_p(T(A))$ is compact metrizable. By Lemma~\ref{NamiokaDuality2}
	applied to $T(F)\subset C(B^*)$, $F$ is fragmented on $B^*$.
	The converse follows by restriction to $\delta(X)$.

	(2) Given a sequence in an eventually fragmented family on $X$, choose
	a subsequence whose range is fragmented on $X$. By (1) its range is
	fragmented on $B^*$. Restriction again gives the converse. See also
	\cite[Proposition~4.19]{GM-rose12}. The characterizations as Asplund
	and tame subsets are Definition~\ref{d:AspSubsetInBan}.
\end{proof}

For the homeomorphism in Proposition~\ref{p:B-star}(2), tameness
alone suffices under the standing boundedness assumption. The limits
need no longer be of Baire class~$1$. For instance, on the scattered
compactum $D\cup\{\infty\}$ above, the characteristic functions of
finite subsets of $D$ form a fragmented family in $C(X)$ with
$\ch_D$ in its pointwise closure.

\begin{prop}\label{p:tame-integrals}
Let $X$ be compact and $F\subset C(X)$ a bounded tame family.
Then the integral extension induces a homeomorphism
\[
 T\colon\cls_p(F)\longrightarrow\cls_p(T(F)),\qquad
 (Tf)(\mu)=\int_X f\,d\mu .
\]
Here the closures are taken in $\R^X$ and $\R^{B^*}$, respectively.
\end{prop}
\begin{proof}
Restriction to the point masses maps the compactum
$L=\cls_p(T(F))$ continuously onto $\cls_p(F)$.
By Theorem~\ref{f:sub-fr} and Proposition~\ref{p:from X to B*}(2),
$T(F)$ is eventually fragmented on $B^*$. Thus each $h\in L$ is
fragmented, again by Theorem~\ref{f:sub-fr}. It is also affine and
odd, by passage to pointwise limits.

Every fragmented affine real function on a compact convex set is
strongly affine \cite[Theorem~4.21]{LMNS10}
(see also \cite[p.~9, arXiv version]{KRS25}). Hence it takes at the
barycenter of each probability measure its integral against that
measure. For $\mu\in P(X)$ the image of $\mu$ under $x\mapsto\delta_x$
has barycenter $\mu$. Thus $h(\mu)=\int_X h(\delta_x)\,d\mu(x)$.
By affinity, oddness and the Jordan decomposition the formula holds
on all of $B^*$, since $\mu^+(X)+\mu^-(X)\leq1$ there.
So restriction is one-to-one with inverse $T$.
\end{proof}

\begin{cor} \label{c:scattered}
	$C(K)$ is an Asplund space iff the compact space $K$ is scattered.\footnote{In fact,
	$C(K)$ is Rosenthal iff $K$ is scattered. Every Asplund space is Rosenthal.
	If $K$ is nonscattered, it maps continuously onto $[0,1]$. Pullback gives
	an isometric copy of $C[0,1]$ in $C(K)$, and $C[0,1]$ contains a copy of $l_1$.}
\end{cor}
\begin{proof}
By Fact~\ref{f:Asp} and Proposition~\ref{p:from X to B*}(1),
$C(K)$ is Asplund iff $B_{C(K)}$ is fragmented on $K$.
But $\rho_{B_{C(K)}}(x,y)=\|\delta_x-\delta_y\|=2$ for $x\ne y$.
Thus fragmentability means precisely that every nonempty subset
of $K$ has a relatively isolated point.
\end{proof}

\begin{thm} \label{t:frConvHull}
	Let $V$ be a Banach space, $F\subset V$ norm bounded and $K\subset V^*$
	weak$^*$ compact. Put $Q=\overline{\co}^{w^*}(K)$. Then $F$ is fragmented
	on $K$ iff it is fragmented on $Q$. The same equivalence holds for
	eventual fragmentability.
\end{thm}
\begin{proof}
	The restriction operator $r_K\colon V\to C(K)$, given by $r_K(v)(k)=k(v)$,
	is bounded since $K$ is norm bounded by the uniform boundedness principle.
	Consider the weak$^*$ continuous affine map $q=r_K^*|_{P(K)}$. For
	$\mu\in P(K)$ and $v\in V$,
	\[
	  q(\mu)(v)=\int_K k(v)\,d\mu(k).
	\]
	In particular $q(\delta_k)=k$. Since $P(K)$ is the weak$^*$-closed convex
	hull of $\delta(K)$ in $C(K)^*$, its compact convex image is exactly $Q$.

	If $F$ is fragmented on $K$, Proposition~\ref{p:from X to B*}(1) applied
	to $r_K(F)\subset C(K)$ gives fragmentability of the evaluations on
	$B_{C(K)^*}$, hence on $P(K)$. These evaluations on $P(K)$ are precisely
	the pullbacks by $q$ of the evaluations on $Q$. Lemma~\ref{r:fr1}(1)
	therefore gives fragmentability on $Q$. For an eventually fragmented $F$,
	use Proposition~\ref{p:from X to B*}(2) and apply Lemma~\ref{r:fr1}(1) to the
	range of each selected fragmented subsequence. Both converses follow by
	restriction to $K$.
\end{proof}

\begin{cor}\label{c:norm-fragmented-hull}
	(Namioka \cite[Thm 2.5]{Nam})
	Let $K \subset V^*$ be a $w^*$-compact norm fragmented subset of the dual $V^*$ of a Banach space $V$. Then $\overline{co}^{w^*}(K)$ is also norm fragmented. The same is true for the $w^*$-closed absolutely convex hull of $K$.
\end{cor}
\begin{proof}
	Apply Theorem~\ref{t:frConvHull} to $F=B_V$, whose evaluations induce the
	norm distance on $V^*$. The compact sets $K$ and $-K$ are both norm
	fragmented, so their union is norm fragmented by Lemma~\ref{simple-fr}(8).
	Over the real field the weak$^*$-closed convex hull of this union is the
	weak$^*$-closed absolutely convex hull of $K$. Apply the theorem once more.
\end{proof}

\begin{lem} \label{l:Fab}
	(Fabian \cite[Lemma~1.5.3]{Fa}, see also \cite[Lemma~7.2]{Me-FRepres03})
	Let $K$ be a compact space, let $F \subset B_{C(K)}$ be a nonempty set, and consider on $C(K)^*$ the pseudometric
	$\rho_F$ defined as
	$$
	\rho_F(\lambda,\mu)=\sup_{f\in F}\bigl|\lan f,\lambda-\mu\ran\bigr|,\qquad \lambda,\mu\in C(K)^*.
	$$
	Assume that $(K,\rho_F)$ (as a subset of $C(K)^*$) is separable. Then $(C(K)^*,\rho_F)$ is also separable.
\end{lem}
\begin{proof}
Put $B^*=B_{C(K)^*}$. By Proposition~\ref{p:B-star},
$\cls_p(T(F))$ is compact metrizable. For $\lambda,\mu\in B^*$ we have
	$\rho_F(\lambda,\mu)=\sup_{f\in F}|(Tf)(\lambda)-(Tf)(\mu)|$.
	Theorem~\ref{NamiokaDuality1} applied to $T(F)$ now gives separability
	of $(B^*,\rho_F)$. Each $nB^*$ is separable by scaling, and
	$C(K)^*=\bigcup_{n\geq 1}nB^*$.
\end{proof}

\begin{lem} \label{l:convFr} \
	\begin{enumerate}
		\item 	Let $F$ be a fragmented family of real valued functions on $X$. Then $co (F)$ is also fragmented.
		\item Let $X$ be compact and let $F\subset C(X)$ be norm bounded.
		If $F$ is eventually fragmented, then ${\co}(F)$ is eventually fragmented.
	\end{enumerate}
\end{lem}
\begin{proof}
	(1) On any piece where every $f\in F$ has $\eps$-small image,
	every convex combination of members of $F$ also has $\eps$-small image,
	by the triangle inequality.

	(2) By Theorem~\ref{f:sub-fr}, $F$ is a Rosenthal family for $X$.
	By \cite[Proposition~4.15]{GM-rose12}, so is its convex hull. Applying
	Theorem~\ref{f:sub-fr} again gives eventual fragmentability of ${\co}(F)$.
\end{proof}

\begin{lem} \label{l:DenseDualImage}
	Let $j \colon V_1 \to V_2$ be a continuous linear operator between Banach spaces
	such that the range of $j^*\colon V_2^*\to V_1^*$ is norm dense in $V_1^*$.
	Let $F$ be a norm bounded subset of $V_1$.
	\begin{enumerate}
		\item If $j(F)$ is a tame subset in $V_2$ then $F$ is a tame subset in $V_1$.
			\item If $j(F)$ is an Asplund subset in $V_2$ then $F$ is an Asplund subset in $V_1$.
	\end{enumerate}
\end{lem}
\begin{proof}
Let $C$ be a nonempty countable subset of $F$, and write
$\rho_C(u,v)=\sup_{x\in C}|(u-v)(x)|$ for $u,v\in V_1^*$. Suppose
that $j(C)$ is fragmented on $B_{V_2^*}$. By Theorem~\ref{t:countDetermined},
$(B_{V_2^*},\rho_{j(C)})$ is separable. The same holds on $V_2^*$,
which is the union of the integer multiples of its unit ball. Since
\[
 \rho_C(j^*u,j^*v)=\rho_{j(C)}(u,v) \qquad(u,v\in V_2^*),
\]
$j^*(V_2^*)$ is $\rho_C$-separable. Put $R=\sup_{x\in C}\|x\|<\infty$.
The inequality $\rho_C(u,v)\leq R\|u-v\|$ and norm density show that
$j^*(V_2^*)$ is $\rho_C$-dense in $V_1^*$. Thus $(B_{V_1^*},\rho_C)$
is separable, and $C$ is fragmented on $B_{V_1^*}$ by
Theorem~\ref{t:countDetermined}.

(1) Given a sequence in $F$, tameness of $j(F)$ gives a subsequence
whose image is fragmented on $B_{V_2^*}$. The preceding argument
applied to the range of this subsequence gives fragmentability on
$B_{V_1^*}$, as required by Definition~\ref{d:AspSubsetInBan}
(see also Theorem~\ref{f:sub-fr}).

(2) If $j(F)$ is an Asplund subset, its subfamily $j(C)$ is fragmented
for every countable $C\subset F$. Hence every such $C$ is fragmented
on $B_{V_1^*}$. Theorem~\ref{t:countDetermined} gives the same for $F$.
\end{proof}

\sk

Here we include a note about $l_2$-sums.
Let $\{V_i\}_{i \in I}$ be a family of Banach spaces. Recall that the $l_2$-sum of this family, denoted by $V:=(\Sigma_{i \in I} V_i)_{l_2}$,
is defined as the space of all functions $(x_i)_{i \in I}$ on $I$ such that $x_i \in V_i$ and
$$
||x||:=(\sum_{i \in I} ||x_i||^2)^{\frac{1}{2}} < \infty.
$$

\begin{lem} \label{l:sum} \
	\ben
	\item $V^*=(\Sigma_{i \in I} V_i)_{l_2}^*=(\Sigma_{i \in I} V_i^*)_{l_2}$ and the pairing $V \times V^* \to \R$ is defined by
	$\lan v, f \ran = \sum_{i \in I} f_i(v_i)$.
\item Let $h_i\colon S\to\Theta(V_i)$, $i\in I$, be co-homomorphisms.
The induced co-homomorphism $h\colon S\to\Theta(V)$ is given by
$h(s)((x_i)_{i\in I})=(h_i(s)x_i)_{i\in I}$. It is weakly
(respectively, strongly) continuous if all the $h_i$ are.
	\item If every $V_i$ is reflexive (Asplund, Rosenthal) then $V$ is reflexive (respectively: Asplund, Rosenthal).
\item For every semitopological semigroup $S$ the classes of reflexively
(Asplund, Rosenthal) representable compact $S$-spaces are closed under
countable products. The same holds for weak representations.
	\een
\end{lem}
\begin{proof} (1) This is the usual duality for $l_2$-sums.
See also \cite[Lemma~1.14, arXiv version]{GM-AffComp13} for (1), (3) and
the product construction in (4).

(2) First use (1) on vectors with finite support, then approximate
arbitrary vectors in norm, using $\|h(s)\|\leq 1$ uniformly in $s$.

	(3) The reflexive case follows easily from (1). For the Asplund case see \cite{NP} (or \cite{Fa} for a simpler proof).
	Now suppose that each $V_i$ is Rosenthal. Applying (1) twice gives
	$V^{**}=(\Sigma_{i\in I}V_i^{**})_{l_2}$. Fix $u=(u_i)_{i\in I}\in V^{**}$.
	The coordinate projection $f=(f_j)\mapsto f_i$ from $B_{V^*}$ to
	$B_{V_i^*}$ is weak$^*$ continuous. Since $u_i$ is fragmented on
	$B_{V_i^*}$ by Theorem~\ref{f:RosFr}(2), its pullback $f\mapsto u_i(f_i)$
	is fragmented on $B_{V^*}$ by Lemma~\ref{simple-fr}(2).
	Finite sums of these maps are fragmented, and for every finite $J\subset I$,
	\[
	  \sup_{f\in B_{V^*}}\left|u(f)-\sum_{i\in J}u_i(f_i)\right|
	    \leq \left(\sum_{i\notin J}\|u_i\|^2\right)^{1/2}.
	\]
	The right hand side can be made arbitrarily small. Bounded fragmented
	functions are closed under uniform limits, so $u$ is fragmented on $B_{V^*}$.
	Theorem~\ref{f:RosFr}(2) now shows that $V$ is Rosenthal.

	(4) Let $(h_n,\a_n)$ be proper representations of $(S,X_n)$ on $V_n$
	of the given class, with $\a_n(X_n)\subset B_{V_n^*}$ after rescaling.
	On $V=(\Sigma_{n\geq1}V_n)_{l_2}$ take the co-homomorphism $h$ of (2) and set
	\[
	  \a((x_n)_{n\geq1})=(2^{-n}\a_n(x_n))_{n\geq1}\in B_{V^*}.
	\]
	For each $v\in V$ the evaluations of the finite truncations converge
	uniformly to $\lan v,\a(\cdot)\ran$, so $\a$ is weak$^*$ continuous.
	It is equivariant and separates points by its coordinates, hence embeds
	the compact product. Part (2) gives the required continuity of $h$ and
	(3) gives the required Banach space class. See also \cite[Lemma~3.3]{Me-Hilb08}
	and \cite[Lemma~4.9]{Me-FRepres03}.
\end{proof}

\sk
\section{Circular and linear orders and related structures}
\label{s:CircLinOrd}

Order gives two useful conclusions for dynamics. An order-preserving group action
admits a proper ordered compactification, and order-preserving maps into compact
ordered spaces are fragmented. We will use both conclusions in Section~\ref{Sec-Ros}.

\subsection{Circular order and topology}\label{s:c}

\begin{defin}\label{newC} \cite{Cech,Kok}
A \emph{circular order} (or \emph{c-order}) on $X$ is a ternary relation $R$,
written $[a,b,c]$, with the following properties.
\ben
\item Cyclicity. $[a,b,c]$ implies $[b,c,a]$.
\item Asymmetry. $[a,b,c]$ excludes $[b,a,c]$.
\item Transitivity. $[a,b,c]$ and $[a,c,d]$ imply $[a,b,d]$.
\item Totality. For distinct $a,b,c$ either $[a,b,c]$ or $[a,c,b]$.
\een
\end{defin}
A related triple has three distinct entries. Write
$(a,b)_R=\{x:[a,x,b]\}$, $[a,b]_R=(a,b)_R\cup\{a,b\}$ and
$[a,b)_R=(a,b)_R\cup\{a\}$. A set $D\subseteq X$ is \emph{circularly convex}
if for each $a,b\in D$ it contains $[a,b]_R$ or $[b,a]_R$.

\begin{prop}\label{Hausdorff}
If $|X|\geq3$, the arcs $(a,b)_R$ with $a\ne b$ form a base for a Hausdorff
topology, the \emph{interval topology} of $R$. For $|X|\leq2$ the interval
topology is discrete.
\end{prop}
\begin{lem}\label{c-isclosed}
The relation $R$ is open in $X^3$ for the interval topology.
\end{lem}
Thus, if $[a,b,c]$, there are neighborhoods $U,V,W$ of $a,b,c$ such that
$[u,v,w]$ for all $(u,v,w)\in U\times V\times W$.
See \cite[Proposition~3.1 and Lemma~3.2]{Me-CircTop} for both facts.

A c-ordered set with its interval topology is a \emph{circularly ordered
topological space} (COTS). For a linear order the interval topology is generated
by the open rays, and one speaks of a LOTS. A \emph{generalized} circularly
(linearly) ordered space is an ordered subspace of a COTS (LOTS) with the
subspace topology. In particular, its intrinsic open intervals are open in that topology.

\begin{remark}\label{r:chech} \cite[p.~35]{Cech}
\ben
\item A linear order induces the circular order $[x,y,z]$ given by
$x<y<z$, $y<z<x$ or $z<x<y$.
\item Cutting a circular order at $c$ gives a linear order $\leq_c$ on $X$.
Its least element is $c$, and $a<_c b$ means $[c,a,b]$ for distinct $a,b\ne c$.
Its associated circular order is $R$.
\een
\end{remark}

\begin{defin}\label{c-ordMaps}
A map $f\colon X\to Y$ between c-ordered sets is \emph{circular order preserving}
(COP) if it satisfies both conditions below.
\ben
\item If $[a,b,c]$ and the three images are distinct, then $[f(a),f(b),f(c)]$.
\item Every fiber is circularly convex. Equivalently, if $f(a)=f(c)$, then
$f$ is constant on $[a,c]$ or on $[c,a]$.
\een
For linear orders, \emph{linear order preserving} (LOP) means increasing in
the non-strict sense. In either setting $M_+(X,Y)$ denotes the set of
order-preserving maps, and $H_+(X)$ denotes the group of order-preserving
homeomorphisms of $X$.
\end{defin}
Compositions of COP maps are COP \cite[Section~3]{Me-CircTop}. The second condition matters for a two-point image, where the first is vacuous.
The inverse image of a circularly convex set under a COP map is circularly
convex \cite[Proposition~4.4]{Me-CircTop}.

\begin{defin}\label{d:cycl}
Write $C_n$ for the circular order on $\{0,\ldots,n-1\}$ induced by the usual
linear order. A \emph{cycle} $(x_0,\ldots,x_{n-1})$ in $X$ is the image of
$C_n$ under a COP map $i\mapsto x_i$. An \emph{injective cycle} lists distinct
points in their cyclic order.
\end{defin}
In particular, a COP map sends cycles to cycles. For example, a standard coloring of a cyclic partition by half-open arcs
(Definition~\ref{d:ColFun}) is an onto COP map to a finite cycle. The fibers of a
general onto COP map to a finite cycle are convex blocks in cyclic order and
can have other endpoint types.

\begin{defin}\label{d:COsystem}
A compact $S$-system is \emph{circularly orderable} if it admits a compatible
circular order for which each $s$-translation is COP. Denote this class by
$\mathrm{CODS}$ and the corresponding linearly orderable class by $\mathrm{LODS}$.
\end{defin}

\begin{prop}\label{inclusion}
Every compact LOTS carries the topology of its associated circular order.
In particular, $\mathrm{LODS}\subseteq\mathrm{CODS}$.
\end{prop}
\begin{proof}
Circular open arcs are open in the linear interval topology, since each is an
open interval or a union of two open rays. The continuous identity from the
compact LOTS to the Hausdorff COTS is a homeomorphism. An increasing map
preserves the induced circular order.
\end{proof}

\begin{prop}\label{cover}
For each $c$ in a COTS $X$ there is a LOTS $X(c)=[c^-,c^+]$ and a continuous
closed COP quotient $q_c\colon X(c)\to X$ identifying the two endpoints.
It is a homeomorphism off the endpoints, and $X(c)$ is compact if $X$ is compact.
\end{prop}
\begin{proof}
In the cut order of Remark~\ref{r:chech}(2), write $c^-$ for its least point
$c$ and adjoin a greatest point $c^+$. Set $q_c(c^-)=q_c(c^+)=c$ and
$q_c(x)=x$ elsewhere. Away from $c$ this identifies the interval
neighborhoods. At $c$ an arc containing $c$ pulls back to the union of an
initial and a final neighborhood of the two endpoints. The map is perfect
by \cite[Corollary~6.3]{Me-CircTop}, which also gives the compactness assertion.
For the usual circle this is the quotient $[0,1]\to\T$.
\end{proof}

\subsection*{Ordered $G$-compactifications}

For background on ordered spaces see L.~Nachbin~\cite{Nach}.

\begin{thm}\label{t:NovakUniformityInternal}
Let a topological group $G$ act continuously by order-preserving maps on a
generalized circularly (linearly) ordered space $X$. Then $X$ admits a proper ordered $G$-compactification, given by a dense
equivariant order and topological embedding into a compact COTS (LOTS)
with a continuous order-preserving $G$-action.

For a COTS one may take Nov\'ak's regular completion $\nu\colon X\to X_r$.
Every proper COP compactification $j\colon X\to K$ admits a unique continuous
COP surjection $p\colon K\to X_r$ with $p j=\nu$. For a LOTS the corresponding
least ordered compactification is the Dedekind completion with missing endpoints adjoined.
\end{thm}
\begin{proof}[Proof sketch]
Suppose first that $X$ is a COTS with at least three points. To each injective
cycle $F=(a_1,\ldots,a_n)$, $n\geq3$, associate the star cover
\[
  \mathcal C_F=\{(a_i,a_{i+2})_R:1\leq i\leq n\},
  \qquad \text{indices modulo }n.
\]
These covers form a base of a compatible precompact uniformity on $X$ whose
completion is $X_r$. Minimality is \cite[Theorem~8.7]{Me-CircTop}.
The translations carry $\mathcal C_F$ to $\mathcal C_{gF}$, and the action
is equiuniform for this uniformity \cite[Theorems~9.5 and~10.1]{Me-CircTop}.
Theorem~\ref{t:samuel} now gives the continuous action on the completion.
Its translations preserve the extended order. A space with at most two points
is already compact. For a LOTS one uses finite chains and the linear interval
uniformity \cite[Theorems~9.6 and~10.1]{Me-CircTop}.

For a generalized ordered space, first embed $X$ densely, with its given
topology and order, into its canonical ordered extension with the interval
topology. The action extends continuously to this space
\cite[Proposition~7.15]{Me-CircTop}. Applying the preceding construction
gives the required compactification \cite[Corollary~10.2]{Me-CircTop}.
\end{proof}

For example, the translations of $\R$ fix both added endpoints of its linear
compactification $[-\infty,+\infty]$. For the associated circular order the
regular completion identifies these ends, giving a circle with one fixed point.

\begin{remark}\label{r:prescribed-ordered-comp}
Suppose instead that a proper ordered compactification of $X$ is prescribed.
If $G$ is locally compact or connected and each $g$-translation extends
continuously to that compactification, the extensions form a jointly continuous
action \cite[Theorem~10.5 and Remark~10.6]{Me-CircTop}. Uniqueness of the
extensions on the dense subspace gives the action law.
\end{remark}

\subsection*{Fragmentability of order-preserving maps}

\begin{thm}\label{monot} \cite[Theorem~11.4]{Me-CircTop}
Let $X$ be a generalized circularly ordered space and $K$ a compact COTS with
its compatible uniformity. Every COP map $f\colon X\to K$ is fragmented.
The analogous assertion holds for a generalized linearly ordered space $X$,
a compact LOTS $K$, and a LOP map $f$.
\end{thm}
\begin{proof}
Fix an entourage $\varepsilon$ of $K$ and a nonempty subset $B\subseteq X$.
Each point of $K$ has a convex open neighborhood that is $\varepsilon$-small.
By compactness finitely many of these cover $K$. If $B$ has an isolated point,
its singleton suffices. Otherwise $B$ is infinite, and some member of the cover
has a convex preimage $C$ containing three distinct points of $B$.

If $C=X$, use $B$ itself. Otherwise, in the circular case cut at a point
$w\in X\setminus C$ and arrange the three points as $u<_w v<_w z$. The arc
$[z,u]_R$ contains $w$, so convexity gives $[u,z]_R\subseteq C$.
Thus $B\cap(u,z)_R$ is a nonempty relatively open subset of $B$ with $\varepsilon$-small
image. In the linear case the interval between the outer two points works directly.
\end{proof}
For Polish $X$ and metrizable $K$ the map is of Baire class~$1$ by
Lemma~\ref{Baire-1}(2). The same fragmentation proof works when the target
has a compatible precompact convex uniformity, since each entourage then admits a
finite cover by small convex sets \cite[Corollary~9.3 and Theorem~11.4]{Me-CircTop}.

\section{Functions of bounded variation on ordered sets and treelike structures}
\label{s:orderedBV}

For increasing maps into a real interval, Example~\ref{ex:tame}(1) gives
tameness. A common bound on variation gives a more general sufficient condition.
We treat linear and circular orders together before passing to median pretrees.

\subsection{Variation on linearly and circularly ordered sets}\label{s:H}

\begin{defin}\label{d:BVord}\label{d:BV}
Let $f\colon X\to(M,d)$ be a map to a metric space. For a linearly ordered
set $X$ its \emph{linear variation}\index[t]{variation!linear} $\Upsilon_{\mathrm{lin}}(f)$ is the
supremum, over finite chains $x_1<\cdots<x_n$, of
\begin{equation}\label{BV1}
   \sum_{i=1}^{n-1} d(f(x_i),f(x_{i+1})).
\end{equation}
For a c-ordered set $X$ its \emph{circular variation}\index[t]{variation!circular}
$\Upsilon_{\mathrm{circ}}(f)$ is the supremum, over finite injective cycles
$(x_1,\ldots,x_n)$, of
\begin{equation}\label{eq2}
   \sum_{i=1}^{n} d(f(x_i),f(x_{i+1})), \qquad x_{n+1}=x_1 .
\end{equation}
In each case $BV_r(X,M)$ consists of the maps of variation at most $r$.
Write $BV(X,M)$ for the union over $r>0$, and $BV(X)$ when $M=\R$.
\end{defin}
In the circular sum the closing edge is counted, even for a two-point cycle.
Allowing cycles with repeated entries gives the same supremum, since equal entries
form a single cyclic block and consecutive repetitions contribute zero.
Thus precomposition with a COP map cannot increase circular variation.
In particular, a coloring of a partition into $m$ circular intervals with values
in $[a,b]$ has variation at most $m(b-a)$.

\begin{lem}\label{r:FinCol}
Let $X$ be c-ordered, $c\in X$ and $q_c\colon X(c)\to X$ the cut
map of Proposition~\ref{cover}. For every map $f$ from $X$ to a
metric space $(M,d)$ we have
\[
 \Upsilon_{\mathrm{circ}}(f)=\Upsilon_{\mathrm{lin}}(f\circ q_c).
\]
\end{lem}
\begin{proof}
Compare \cite[Lemma~12.12]{Me-CircTop}. A chain in $X(c)$ projects
to a cycle in $X$, and closing it can only increase its sum.
Conversely, insert $c$ in its proper place in any injective cycle
missing $c$. By the triangle inequality the sum cannot decrease.
Starting at $c$, the enlarged cycle lifts, including its closing edge,
to a chain from $c^-$ to $c^+$.
\end{proof}

\begin{lem}\label{l:BVprop}
For either order, $BV_r(X,M)$ is pointwise closed in $M^X$, and hence compact
if $M$ is compact. For a linear order every increasing map $X\to[a,b]$ has
variation at most $b-a$. Every real function of bounded linear variation
is a difference of two bounded increasing functions.
\end{lem}
\begin{proof}
Each finite variation sum is continuous in the pointwise topology. For an
increasing real function the sum telescopes. More generally, if
$f\in BV(X,M)$ on a linearly ordered set, put
$u(x)=\Upsilon_{\mathrm{lin}}(f|_{(\leftarrow,x]})$. Appending
$x$ if necessary and then $y$ gives
\begin{equation}\label{eq:variation-control}
 d(f(x),f(y))\leq u(y)-u(x)\qquad(x<y).
\end{equation}
Thus $u$ is bounded and increasing. For real $f$ the same holds
for $u-f$, since finite variation bounds the oscillation of $f$.
\end{proof}

\begin{cor}\label{c:BVisFr}
Every map of bounded variation from a LOTS or a COTS into a
metric space is fragmented.
\end{cor}
\begin{proof}
On a LOTS the function $u$ above is fragmented by Theorem~\ref{monot}.
By \eqref{eq:variation-control} every small fragment for $u$ works
for $f$. On a nonempty COTS cut at $c$ and apply Lemma~\ref{r:FinCol}
and the linear case to $f\circ q_c$. This gives fragmentability of
$f$ on the open set $X\setminus\{c\}$, since $q_c$ is a homeomorphism
off the endpoints. Only the singleton $\{c\}$ remains to be tested.
Compare \cite[Theorem~12.16]{Me-CircTop}.
\end{proof}

\begin{thm}\label{newprinciple}\label{np}\label{X(c)} \cite{Me-Helly,Me-CircTop}
For every linearly or circularly ordered set $X$, every finite $r\geq0$
and every compact real interval $[a,b]$, the family $BV_r(X,[a,b])$ is tame.
\end{thm}
\begin{proof}
Suppose first that $X$ is linearly ordered and that the family contains an
independent sequence with thresholds $s<t$. For its first $n$ functions,
choose a point for each of the $2^n$ low/high patterns and list the chosen
points in increasing order. At consecutive points at least one function
changes by more than $t-s$, since their patterns differ. Summing first over
all functions and then over consecutive points gives
\[
                 (2^n-1)(t-s)\leq nr .
\]
This is impossible for large $n$. In the circular case pull back along $q_c$.
The pullbacks have linear variation at most $r$ by Lemma~\ref{r:FinCol},
and surjectivity of $q_c$ preserves every witness to independence.
\end{proof}

\begin{thm}[Helly's selection theorem]\label{t:GenH}\label{t:HellyClassic}
Let $X$ be a linearly or circularly ordered set and $M$ a compact metric
space. For each $r\geq0$, $BV_r(X,M)$ is sequentially compact in the pointwise
topology. In particular, a sequence of maps $[a,b]\to[c,d]$ with a common
bound on linear variation has a pointwise convergent subsequence.
\end{thm}
\begin{proof}
Composition with $d(\cdot,z)$, $z\in M$, cannot increase variation.
Thus Theorem~\ref{newprinciple} and Corollary~\ref{c:tame-selection}
give a pointwise convergent subsequence. Apply Lemma~\ref{l:BVprop}
to its limit. See \cite{Me-Helly} and
\cite[Theorems~12.11 and~12.14]{Me-CircTop}.
\end{proof}

\subsection*{Functions on treelike structures} %
\label{s:pretrees}

In this section we consider pretrees;
a useful treelike structure that naturally generalizes several important structures
including linear orders and the betweenness relation on dendrons.
By a \textit{pretree} (see for example \cite{B,Mal14}) we mean a pair $(X,R)$, where
$X$ is a set and $R$ is a ternary relation on $X$
(we write $\lan a,b,c \ran$ to denote $(a,b,c) \in R$) satisfying the following three axioms:
\begin{itemize}
	\item [(B1)] $\lan a,b,c \ran \Rightarrow \lan c,b,a \ran$.
	\item [(B2)] $\lan a,b,c \ran \wedge \lan a,c,b \ran \Leftrightarrow b=c$.
	\item [(B3)] $\lan a,b,c \ran \Rightarrow \lan a,b,d \ran  \vee \lan d,b,c \ran$ for every $d \in X$.
\end{itemize}

It is convenient to use also an interval approach. For every $u,v \in X$ define
$$
[u,v]:=\{x \in X: \lan u,x,v \ran\}
$$

In the list of properties below the first four conditions (A0),(A1),(A2),(A3),
as a system of axioms, is equivalent to the above definition via (B1), (B2), (B3)
(see \cite{Mal14}).

\begin{lem} \label{l:PropPretree} \
	In every pretree $(X,R)$ we have
	\begin{itemize}
		\item [(A0)] $[a,b] \supseteq \{a,b\}$.

		\item [(A1)] $[a,b]=[b,a]$.
		\item [(A2)] If $c \in [a,b]$ and $b \in [a,c]$ then $b=c$.

		\item [(A3)]  $[a,b] \subseteq [a,c] \cup [c,b]$ for every $a,b,c \in X$.

		\item [(A4)] $[a,b] = [a,c] \cup [c,b]$ for every $a,b \in X, c \in [a,b]$.
		\item [(A5)]  If $b \in [a,c]$ and $c \in [a,d]$ then $c \in [b,d]$.

	\end{itemize}
\end{lem}

\begin{defin} \label{d:monot2}
A map $f\colon X\to Y$ between pretrees is \textit{monotone} if it preserves
betweenness, that is, $f[u,v]\subseteq[f(u),f(v)]$ for every $u,v\in X$.
We denote these maps by $M(X,Y)$ and write $M(X)$ when $Y=\R$.
Continuity is not required. On a linearly ordered set both increasing and
decreasing real functions are monotone in this sense.
\end{defin}

Following \cite{Mal14} we define the so-called \textit{shadow topology} $\tau_s$ on $(X,R)$.
Given an ordered pair $(u,v) \in X^2, u \neq v$,
let
$$
S^v_u:=\{x \in X: u \in [x,v]\}
$$
be the \textit{shadow} in $X$ defined by the ordered pair $(u,v)$.
Pictorially, the shadow $S^v_u$ is
cast
by a point $u$ when the light source is located at the point $v$.
The family $\mathcal{S} = \{S^v_u\colon  u,v \in X, u \neq v\}$ is a subbase for the closed sets
of the topology $\tau_s$.

In the case of a linearly ordered set we get the interval topology.
In general, for an abstract pretree the shadow topology is
often
(but not always) Hausdorff.
Furthermore, by \cite[Theorem 7.3]{Mal14} a pretree equipped with its shadow topology is Hausdorff
if and only if, as a topological space, it can be embedded into a dendron.
A related characterization of the Hausdorff spaces embeddable in
a dendron is the existence of a cross-free closed subbase
\cite[Theorem~6.6]{Mill-Wattel}. By Corollary~\ref{c:DisWRN} and
restriction to a subspace we obtain the following consequence.
\begin{cor}\label{c:pretree-WRN}
	Every Hausdorff pretree (e.g., linearly ordered topological space) is a WRN topological space.
\end{cor}

For a triple $a,b,c$ in a pretree $X$, the intersection
$[a,b]\cap[b,c]\cap[c,a]$ has at most one point \cite[p.~14]{B}.
When it is nonempty, its unique point is the \textit{median} $m(a,b,c)$.
A \textit{median pretree}\index[t]{median pretree} is a pretree in which every triple has a median.

A \textit{median algebra} is a pair $(X,m)$ with a map $m\colon X^3\to X$
satisfying the following identities \cite{B,Vel}.
\begin{itemize}
\item [(M1)] $m(x,x,y)=x$.
\item [(M2)] $m(x,y,z)=m(y,x,z)=m(y,z,x)$.
\item [(M3)] $m(m(x,y,z),u,v)=m(x,m(y,u,v),m(z,u,v))$.
\end{itemize}
Its intervals are $[a,b]_X=\{x\in X:m(a,x,b)=x\}$.
A subset is convex if it contains $[a,b]_X$ whenever it contains $a,b$.

\begin{remark} \label{r:med} \
	\ben
	\item The median makes every median pretree a median algebra with the
    original intervals. The nontrivial median pretrees are precisely the
    rank-one median algebras. Equivalently, a median algebra with at least
    two points is a median pretree exactly when it contains no median
    subalgebra isomorphic to the square $\{0,1\}^2$
    \cite[Section~2]{Me-TameMedian}.  See Definition~\ref{d:med-wall} for the general notion of rank.
	\item A map $f \colon X_1 \to X_2$ between two median algebras is monotone (i.e., interval preserving)
	if and only if $f$ is median-preserving (\cite[page 120]{Vel}) if and only if $f$ is convex (\cite[page 123]{Vel}). Convexity of $f$ means that the preimage of a convex subset is convex.

	\item Every median pretree is Hausdorff %
	in its shadow topology (\cite[Theorem 7.3]{Mal14}).
	\een
\end{remark}

A \textit{compact (median) pretree} is a (median) pretree $(X,R)$ for which the shadow topology  $\tau_s$ is compact.

\begin{examples} \label{ex:median} \
	\ben
	\item %
	A compact connected space $X$ is said to be a \textit{dendron} if for every two distinct points $a,b \in X$ there exists $c \in X$ such that $c$ separates $a$ and $b$.
	Every dendron $D$ is a compact median pretree with respect to the standard betweenness relation $R_B$.
	Its shadow topology is just the given compact Hausdorff topology on $D$ (see \cite{Mal14,Mill-Wattel}).

	\item Every linearly ordered set is a median pretree. Its shadow topology is just the interval topology of the order.
	\item Let $X$ be a \textit{$\Z$-tree} (a median pretree with finite intervals $[u,v]$).
	Denote by $Ends(X)$  the set of all its ends.
	According to \cite[Section 12]{Mal14} the set $X \cup Ends(X)$ carries a natural
	$\tau_s$-\textit{compact} median pretree structure.
	\een
\end{examples}

\begin{prop} \label{p:mRetr}
	Let $(X,R)$ be a median pretree. Then the retraction map
	$$
	\phi_{u,v}\colon  X \to [u,v], \ x \mapsto m(u,x,v)
	$$
	is monotone and continuous in the shadow topology for every $u, v \in X$.
\end{prop}
\begin{proof}
Write $\phi=\phi_{u,v}$. It fixes $[u,v]$ by the definition of the interval.
The median identity
\[
 \phi(m(x,y,z))=m(\phi(x),\phi(y),\phi(z))
\]
gives monotonicity by Remark~\ref{r:med}(2)
\cite[Proposition~4.5]{GM-D}.

For continuity suppose $u\ne v$, the constant case being immediate.
Order $[u,v]$ from $u$ to $v$. Its order topology is its subspace topology
\cite[Lemma~2.3(3),(5)]{Me-PretrBV}. We claim that
\[
 \phi^{-1}[u,w]=S_w^v\quad(w\in[u,v)),\qquad
 \phi^{-1}[w,v]=S_w^u\quad(w\in(u,v]).
\]
Indeed, put $p=\phi(x)$. If $w\in[x,v]\cap[u,v]$, then monotonicity gives
$w=\phi(w)\in[p,v]$. Conversely, $[p,v]\subseteq[x,v]$ since $p\in[x,v]$.
Thus $w\in[x,v]$ exactly when $p\in[u,w]$, proving the first equality.
Interchanging $u$ and $v$ gives the second. These closed rays form a closed
subbase of $[u,v]$, and their inverse images are shadows.
\end{proof}

\begin{thm} \label{p:ConvFun} \cite[Theorem~4.6]{GM-D}
On a median pretree $X$, no pair of monotone real functions is independent.
\end{thm}
\begin{proof}
Suppose that $f_1,f_2$ are independent with thresholds $s<t$. Write
$A_i=f_i^{-1}(-\infty,s)$ and $B_i=f_i^{-1}(t,\infty)$. These sets are
convex by Remark~\ref{r:med}(2). Choose witnesses
\[
 a\in A_1\cap B_2,\qquad b\in A_1\cap A_2,\qquad
 c\in B_1\cap A_2,\qquad d\in B_1\cap B_2.
\]
The median $p=m(a,c,d)$ belongs to $[c,d]\cap[d,a]\subseteq B_1\cap B_2$.
It also belongs to $[a,c]\subseteq[a,b]\cup[b,c]\subseteq A_1\cup A_2$
by (A3) of Lemma~\ref{l:PropPretree}. This contradicts
$A_i\cap B_i=\emptyset$ for $i=1,2$.
\end{proof}

\sk
\subsection*{Generalized Helly's selection principle on median pretrees}

\begin{thm} \label{GenHellyThm} \cite[Theorem~4.9]{GM-D}
On a median pretree $X$, every uniformly bounded sequence of monotone
real functions has a subsequence converging pointwise to a monotone function.
\end{thm}
\begin{proof}
Apply Theorem~\ref{p:ConvFun} and Corollary~\ref{c:tame-selection}.
The limit preserves the median identity by continuity of the real median.
\end{proof}

\begin{cor} \label{c:Helly}
For every median pretree $X$ and compact real interval $[c,d]$, the space
$M(X,[c,d])$ is compact and sequentially compact in the pointwise topology.
\end{cor}
\begin{proof}
The equations expressing preservation of the median define a closed subset
of $[c,d]^X$. Sequential compactness follows from Theorem~\ref{GenHellyThm}.
\end{proof}

\begin{remark}\label{r:Helly-rank}
Theorem~\ref{GenHellyThm} extends to median algebras of finite rank,
and even of subinfinite rank \cite[Theorem~4.1]{Me-TameMedian}.
See Corollary~\ref{c:med-helly} for a version with median range.
For functions with a common bound on their variation, the selection theorem
below applies to median algebras of arbitrary rank.
\end{remark}

\subsection*{Functions of bounded variation on median algebras}

Let $(X,m)$ be a median algebra. Two distinct points $a,b$ of a subset
$Y\subseteq X$ are \textit{$Y$-adjacent} if $[a,b]_X\cap Y=\{a,b\}$.
Write $adj(Y)$ for the set of these unordered pairs.

\begin{defin} \label{d:BVnew} \cite[Definition~3.3]{Me-PretrBV}
Let $f\colon X\to\R$ be bounded. For a finite median subalgebra
$\sigma\subseteq X$, put
\begin{equation} \label{nBV1}
 \Upsilon(f,\sigma):=\sum_{\{a,b\}\in adj(\sigma)}|f(a)-f(b)|.
\end{equation}
The \textit{variation} $\Upsilon(f)$ is the supremum of these sums over
all finite median subalgebras of $X$. Write $BV_r(X)$ for the functions
with $\Upsilon(f)\le r$, where $0\le r<\infty$, and $BV_r(X,[c,d])$ for
those taking values in $[c,d]$. Then $BV(X)=\bigcup_{r\ge0}BV_r(X)$.
For maps to a metric space $(M,d)$ use $d(f(a),f(b))$ in
\eqref{nBV1} and write $BV_r(X,M)$.\index[t]{variation!on median algebras}
\end{defin}

The space $BV(X)$ is closed under linear operations. On a linearly ordered
set every finite subset is a median subalgebra, and its adjacent pairs are
the consecutive pairs. Thus Definition~\ref{d:BVnew} recovers the linear
variation in Definition~\ref{d:BVord}. On a median pretree, every monotone
$h\colon X\to[c,d]$ satisfies $\Upsilon(h)\le d-c$
\cite[Corollary~3.10(2)]{Me-PretrBV}.

Already on the square $X=[0,1]^2$ with coordinatewise median, a bounded
median-preserving function can have infinite variation
\cite[Example~3.8(4)]{Me-PretrBV}. For instance, let $h(x,y)$ be $1$
when $x\ge 1/2$ and $0$ otherwise. It preserves medians as the composition
of the first projection with an increasing map. For distinct
$t_1,\ldots,t_N\in[0,1]$, the set $\sigma=\{0,1\}\times\{t_1,\ldots,t_N\}$
is a median subalgebra. Each of its $N$ horizontal adjacent pairs contributes
$1$ to $\Upsilon(h,\sigma)$, so $\Upsilon(h)=\infty$.

For a real function $f$ let $\omega_f(x)=\inf_{U\in N_x}\diam f(U)$
be its oscillation at $x$.

\begin{thm}\label{t:GenHelly} \
\ben
\item Let $X$ be a Hausdorff topological median algebra, i.e.,
$m\colon X^3\to X$ is continuous. Every $f\in BV(X)$ is fragmented and
\begin{equation}\label{eq:median-osc}
 \sum_{x\in X}\omega_f(x)\leq\Upsilon(f).
\end{equation}
In particular $f$ has at most countably many discontinuities.
This applies to every median pretree with its shadow topology.
If $X$ is compact or Polish, $f$ has the point of continuity property.
For Polish $X$ it is of Baire class~$1$.
\item For every median algebra $X$ and $0\leq r<\infty$, the family
$BV_r(X,[c,d])$ is tame for each compact real interval $[c,d]$.
For every compact metric space $M$, $BV_r(X,M)$ is sequentially
compact in the pointwise topology.
\een
\end{thm}
\begin{proof}
We use a simple observation. A finite median subalgebra $\sigma$
is connected by its adjacent pairs. Indeed, to join two nonadjacent
distinct points $a,b$ choose $z\in[a,b]_\sigma\setminus\{a,b\}$.
Both $[a,z]_\sigma$ and $[z,b]_\sigma$ are proper subintervals.
Induction on the size of the interval gives a simple path in
$[a,b]_\sigma$.

(1) For compact or Polish median pretrees the fragmentability
assertion is \cite[Theorem~3.13]{Me-PretrBV}. To prove
\eqref{eq:median-osc} fix distinct $x_1,\ldots,x_N$ in $X$.

We claim that there are neighborhoods $U_i$ of $x_i$ such that
any two intervals with both endpoints of one in $U_i$ and both
endpoints of the other in $U_j$, $i\ne j$, are disjoint. Indeed,
if $z\in[p,q]\cap[r,s]$, then $w=m(r,p,s)$ belongs to
$[p,z]\subseteq[p,q]$. To see that $w\in[p,z]$, check each
halfspace coordinate (Fact~\ref{f:med-walls}). If $p,z$ agree
in a coordinate then at least one of $r,s$ has this value since
$z\in[r,s]$, so $w$ has this value as well. Thus intersection
of the intervals implies
\[
              m(p,q,m(r,p,s))=m(r,p,s).
\]
This is a closed condition on quadruples. It fails at
$(x_i,x_i,x_j,x_j)$ for $i\ne j$. Shrinking neighborhoods for
the finitely many pairs proves the claim.

Given $\eta>0$, choose $p_i,q_i\in U_i$ with
$|f(p_i)-f(q_i)|>\omega_f(x_i)-\eta/N$. The subalgebra $\sigma$
generated by the endpoints is finite \cite[Remark~2.4(5)]{Me-PretrBV}.
Join each $p_i$ to $q_i$ as above. The paths are disjoint, so
\[
 \sum_{i=1}^N\omega_f(x_i)-\eta
 <\sum_{i=1}^N|f(p_i)-f(q_i)|
 \leq\Upsilon(f,\sigma)\leq\Upsilon(f).
\]
Taking the supremum of the finite sums gives \eqref{eq:median-osc}.
For $\eps>0$ at most $\lfloor\Upsilon(f)/\eps\rfloor$ points have
oscillation at least $\eps$. This proves countability of the
discontinuity set. Moreover, any nonempty subset of $X$ either
meets the complement of this finite exceptional set, giving a
relatively open piece of oscillation $<\eps$, or is itself finite.
Thus $f$ is fragmented. For median pretrees use Remark~\ref{r:med}(3)
and Proposition~\ref{p:med-branch} below. The last assertions follow
from Lemma~\ref{Baire-1}.

(2) For real functions on Polish median pretrees the selection
assertion is \cite[Theorem~3.15]{Me-PretrBV}. For arbitrary rank we
adapt the counting argument of Theorem~\ref{newprinciple}.

Suppose $(f_j)$ is an independent sequence in $BV_r(X,[c,d])$ with
thresholds $s<t$. For the first $n$ functions choose one witness for each
of the $2^n$ low/high patterns. The median subalgebra $\sigma$ generated
by these witnesses is finite \cite[Remark~2.4(5)]{Me-PretrBV}.
Its adjacency graph is connected by the observation above.

Choose a spanning tree of this graph and give each edge $\{u,v\}$ length
$\sum_{j=1}^n |f_j(u)-f_j(v)|$. Its total length is at most
$\sum_{j=1}^n\Upsilon(f_j,\sigma)\le nr$. Walk around the tree, traversing
each edge twice, and list the witnesses in order of first visit. Between
successive witnesses at least one coordinate changes by more than $t-s$.
By the triangle inequality that part of the walk has length at least $t-s$.
Consequently
\[
                    (2^n-1)(t-s)\le 2nr,
\]
which is impossible for large $n$. This proves tameness.

For $f\in BV_r(X,M)$ and $z\in M$ the function $d(f(\cdot),z)$
has variation at most $r$ and takes values in $[0,\diam M]$.
Apply Corollary~\ref{c:tame-selection}. The limit still belongs to
$BV_r(X,M)$ since every finite variation sum is pointwise continuous.
\end{proof}

\newpage
\section*{Notes to Chapter~\thechapter}

Fragmentability already appears implicitly in the work of I.~Namioka
and R.R.~Phelps~\cite{NP} on Asplund spaces. J.E.~Jayne and
C.A.~Rogers introduced the term in their work on Borel
selectors~\cite{JR}. Namioka's paper~\cite{Nam} on Radon--Nikod\'ym
compact spaces and fragmentability has been particularly influential.
It reveals, among other things, a useful duality between separability
for the supremum pseudometric and metrizability in the pointwise
topology (Theorem~\ref{NamiokaDuality1}).

In applications to dynamics it is natural to consider a family of
functions. One has to find a common small fragment for all members
of the family. Applied to the translations of a dynamical system,
this leads to hereditary nonsensitivity. In joint work with
E.~Glasner~\cite{GM-hns06} we studied its connections with Banach
representations. In our subsequent joint work with V.V.~Uspenskij
\cite[Proposition~2.4]{GMU08}, a version of the joint continuity
theorem with continuity assumptions on a dense set of parameters
played an important role in the study of metrizable enveloping
semigroups. See Lemma~\ref{l:FrFa}(2).

H.P.~Rosenthal's celebrated $\ell_1$-theorem~\cite{Ros74} and the
work of J.~Bourgain, D.H.~Fremlin and M.~Talagrand~\cite{BFT} on
pointwise compact families of functions provide two fundamental
tools in the theory of tame dynamical systems. For the connection
with fragmentability, the dual characterization of E.~Saab and
P.~Saab~\cite{SS} and the convex hull theorem of
R.~Haydon~\cite{Hay} are especially useful. The notion of eventual
fragmentability arose in our work with E.~Glasner on representations
on Banach spaces not containing $\ell_1$~\cite{GM-rose12}.

The last two sections illustrate another source of tame families,
coming from order structures. E.~Helly's classical selection theorem
suggests studying families with a common bound on their variation.
For a generalization of Helly's theorem to monotone functions on
linearly ordered sets see S.~Fuchino and Sz.~Plewik~\cite{FP}.
Here it is useful to distinguish the order structure of the domain
from its topology. No topology on the domain is needed for the
selection theorem, whereas a compatible topology leads to
fragmentability and to estimates of the oscillation.

The theory of dendrons provides a natural passage from linear
orders to treelike structures. J.~van Mill and E.~Wattel
\cite[Theorem~6.6]{Mill-Wattel} characterized the Hausdorff spaces
embeddable in dendrons by the existence of a cross-free closed
subbase. The work of B.H.~Bowditch on pretrees~\cite{B} and of
A.V.~Malyutin on the shadow topology~\cite{Mal14} provides a useful
framework for this theory. In joint work with E.~Glasner~\cite{GM-D}
we proved that no two monotone real functions on a median pretree
are independent. This observation leads to a generalized Helly
selection principle. The relation between independence and the
rank of a median algebra will be developed further in
Chapter~\ref{s:MedianAlg}.

\chapter{Representations of small families and actions on Banach spaces}
\label{s:SmallFam}

We return to Problem~\ref{pr:GenActRepr} of the Introduction.

\begin{pr} \label{pr:GenActRepr2}
Let $\K$ be a class of Banach spaces, for example the Hilbert, reflexive,
Asplund or Rosenthal spaces. Which $G$-spaces admit a proper representation
on a space $V\in\K$?
\end{pr}

The classical example is a Fourier--Stieltjes function on a topological
group, given by a matrix coefficient of a unitary representation. For a
Banach co-representation $h\colon G\to\Is(V)$ the corresponding real
coefficient is $m_{v,\psi}(g)=\langle vg,\psi\rangle$, where $v\in V$
and $\psi\in V^*$. For a $G$-space $X$ and a function $f\in C(X)$,
each $x\in X$ gives a function $g\mapsto f(gx)$ on $G$. These functions
arise from the single evaluation map
\[
       fG\times X\longrightarrow\R,\qquad (fg,x)\longmapsto f(gx).
\]
This leads to a question about families of functions
\cite{Me-FRepres03,GM-hns06,GM-rose12,GM-AffComp13,GM-survey14}.

Which abstract evaluation maps $w\colon F\times X\to\R$ can be
realized as a part of the canonical bilinear map $V\times V^*\to\R$
for a Banach space $V\in\K$?

For a bounded family $F\subset C(X)$ on a compact space $X$, its
\emph{envelope} is its pointwise closure $\cls_p(F)$ in $\R^X$.

Let $X$ be a compact $G$-space with jointly continuous action.
Theorem~\ref{t:WRN} characterizes proper representations by the existence
of a norm bounded, $G$-invariant family $F\subset C(X)$ separating the
points of $X$. In the reflexive case the requirement is
$\cls_p(F)\subset C(X)$. In the Asplund case $F$ must be a fragmented
family. In the Rosenthal case $F$ must be tame, equivalently every member
of $\cls_p(F)$ is fragmented (of Baire class~$1$ when $X$ is metrizable),
by Theorem~\ref{f:sub-fr}.

For arbitrary compact $X$, the WAP, HNS and tame systems are precisely
the reflexively, Asplund and Rosenthal \emph{approximable} systems,
respectively. Here approximability means that a family of representations
gives an embedding into their product. For compact metrizable $X$, one
proper representation suffices in each case (Theorem~\ref{t:Bomba}).

The reflexive case illustrates how the evaluation map gives WAP functions.

\begin{ex} \label{e:Eb} \
\ben
\item Let $h\colon G\to\Is(V)$ be a continuous co-representation on a
reflexive space. For fixed $\psi\in V^*$ the bounded linear operator
$L_\psi\colon V\to C(G)$, $v\mapsto m_{v,\psi}$, satisfies
$L_\psi(vg)=L_\psi(v)g$. The orbit $vG$ is relatively weakly compact,
so its image $m_{v,\psi}G$ is relatively weakly compact as well.
Thus $m_{v,\psi}\in\WAP(G)$ \cite[Examples~1.2(f)]{BJM}.
\item Let $(h,\a)$ be a representation of $(G,X)$ on a reflexive
space $V$. Put
$T_v(x)=\langle v,\a(x)\rangle$. The operator $v\mapsto T_v$ is bounded
and linear, and equivariance gives $T_{vg}=T_vg$. The same argument gives
$T_v\in\WAP(X)$. If $\a$ is an embedding, the $T_v$ separate points.
For compact $X$ the closed unital algebra $\WAP(X)$ then equals $C(X)$
by the Stone--Weierstrass theorem.
\een
\end{ex}

Conversely, every WAP function on a $G$-space is a coefficient $T_v$ of
a reflexive representation. In particular every member of $\WAP(G)$ is
a matrix coefficient of a reflexive co-representation
\cite[Theorems~4.6 and~5.1]{Me-FRepres03}.

The corresponding representation theorems for Asplund and tame functions
use Asplund and Rosenthal spaces, respectively \cite{GM-hns06,GM-rose12}.
We first give the factorization for a whole family of functions.

\sk
\section{Davis--Figiel--Johnson--Pe\l{}czy\'nski factorization revisited}

We use the factorization of Davis, Figiel, Johnson and Pe\l{}czy\'nski
\cite{DFJP} and its Asplund-set version in \cite{Fa}.

\begin{lem} \label{l:DFJP}
Let $A$ be a bounded subset of a Banach space $L$. If $A$ is tame
(respectively, Asplund, relatively weakly compact), there exist a
Rosenthal (respectively, Asplund, reflexive) Banach space $V$ and a
continuous linear injection $j\colon V\to L$ such that
$A\subseteq j(B_V)$ and $j^*(L^*)$ is norm dense in $V^*$.
\end{lem}
\begin{proof}
Let $W=\co(A\cup(-A)\cup\{0\})$ be the absolutely convex hull of $A$.
For $n\ge 1$ put
	\begin{equation} \label{bLNO}
		M_n:=2^n W + 2^{-n} B_L.
	\end{equation}
Its Minkowski functional $\|\cdot\|_n$ is an equivalent norm on $L$.
Put $N(v)=(\sum_{n\ge1}\|v\|_n^2)^{1/2}$ and
$V=\{v\in L:N(v)<\infty\}$. The map $v\mapsto(v,v,\ldots)$ identifies
$(V,N)$ with the closed diagonal subspace of the $\ell_2$-sum of
$(L,\|\cdot\|_n)$. Thus $V$ is complete and the inclusion $j\colon V\to L$
is continuous. Moreover, $j^*(L^*)$ is norm dense in $V^*$
\cite[Lemma~1.2.2]{Fa}. Indeed, extend a functional on the diagonal
by Hahn--Banach and truncate its sequence of coordinates
(Lemma~\ref{l:sum}(1)). Each truncation restricts to the sum of
finitely many members of $L^*$ on the diagonal.

We have
	\begin{equation} \label{F0}
		A \subset W \subset j(B_V) \subset \bigcap_{n \in \N} M_n =
\bigcap_{n \in \N} (2^n W + 2^{-n}B_L).
	\end{equation}
Indeed, $\|v\|_n\le 2^{-n}$ for $v\in W$, so $N(v)^2\le\sum_{n\ge1}4^{-n}<1$.
For $0\ne v\in B_V$ all summands in $N(v)^2$ are positive. Hence
$\|v\|_n<1$ and $v\in M_n$ for every $n$.
The evaluations from $A\cup(-A)\cup\{0\}$ on $B_{L^*}$ form an
eventually fragmented family in the tame case and a fragmented family
in the Asplund case. Indeed, a sequence has a subsequence in one of the
three sets, and changing sign preserves the oscillations. In the Asplund
case a single piece witnessing fragmentation for $A$ works for the whole
union. Lemma~\ref{l:convFr} gives the corresponding property for $W$.
In the relatively weakly compact case, $W$ is relatively weakly compact
by the Krein--Smulian theorem, so $V$ is reflexive by \cite[Lemma~1]{DFJP}.

In the first two cases apply Corollary~\ref{l:use} directly to
$j(B_V)\subseteq 2^nW+2^{-n}B_L$. Thus $j(B_V)$ is tame or Asplund,
respectively. By the density of $j^*(L^*)$, Lemma~\ref{l:DenseDualImage}
gives the same property for $B_V$ in $V$. Now use
Theorem~\ref{f:RosFr} and Fact~\ref{f:Asp}.
\end{proof}

In the first three sections, if $S$ has no identity, we apply
Definition~\ref{d:repr} by adjoining an isolated identity to $S$,
acting as the identity on $X$ and represented by $\id_V$.

\sk
\begin{defin} \label{d:dualities}
Let $S$ be a semitopological semigroup, $X$ a compact $S$-space with
separately continuous action, and $\K$ a class of Banach spaces.
\ben
\item For $f\in C(X)$ write $(fs)(x)=f(sx)$. Let $F\subset C(X)$ be
norm bounded and $S$-invariant. An \emph{$F$-representation} of
$(F,S,X)$\index[t]{representation of families} consists of a weakly or
strongly continuous representation $(h,\a)$ on $V$
(Definition~\ref{d:repr}) and a bounded map $\nu\colon F\to V$ satisfying
\[
   \nu(fs)=\nu(f)s,\qquad f(x)=\langle\nu(f),\a(x)\rangle
       \quad(f\in F,\ s\in S,\ x\in X).
\]
Thus the evaluation map factors through the dual pairing.
\begin{equation}\label{diag1}
\xymatrix{F\times X \ar[d]_{\nu\times\a} \ar[r]^{\mathrm{ev}}
 & \R \ar@{=}[d]\\
 V\times V^* \ar[r]_{\langle\cdot,\cdot\rangle} & \R}
\end{equation}

\item We say that $F$ is \emph{weakly $\K$-representable} if $V$ can
be chosen in $\K$ with $h$ weakly continuous. We say
\emph{$\K$-representable} if $h$ can be chosen strongly continuous.
In both cases $\a$ is a bounded weak-star continuous $S$-map. If $F$
separates points, $\a$ is injective and hence an embedding for compact $X$.
\item A representation of the orbit of $f$ means an $F$-representation
for $F=fS^1$, including $f$ itself. We retain this terminology on
noncompact $S$-spaces for bounded continuous functions and bounded $\a$.
Representing the orbit requires realizing $f$ as an evaluation at a
vector. Functions coming from representable compactifications are defined
in Definition~\ref{d:coming1}. See also the remark following
Proposition~\ref{p:FunR=Appr}.

	\een
\end{defin}

For a jointly continuous action on compact $X$, every bounded
$S$-invariant $F\subset C(X)$ is strongly representable on $C(X)$
itself. Take $\nu(f)=f$, $\a(x)=\delta_x$ and $h(s)v=vs$.

\begin{prop} \label{Appr=Repr}
\ben
\item If $X$ is compact metrizable and $\K$ is closed under countable
$\ell_2$-sums, then $\K$-approximability and $\K$-representability of
$(S,X)$ are equivalent. The same holds for weak representations.
\item If $\K$ is closed under closed Banach subspaces and the orbit
$fS^1$ has a weakly continuous $\K$-representation, then its cyclic system
$X_f$ is weakly $\K$-representable. A strongly continuous orbit
representation gives a strongly continuous representation of $X_f$.
\item On cyclic systems, approximability and representability coincide
for each of the reflexive, Asplund and Rosenthal classes, both for weakly
continuous and for strongly continuous representations.
\een
\end{prop}
\begin{proof}
(1) In a product witnessing approximability, countably many coordinates
suffice to embed $X$ by Lemma~\ref{l:t-products}. Take the $\ell_2$-sum
of their representations, weighting the bounded coordinate maps into the
dual balls by $2^{-n}$ after rescaling. The resulting map is a weak-star
embedding, and Lemma~\ref{l:sum}(2) gives the required continuity of $h$.
A proper representation itself witnesses approximability.

(2) For a representation $(\nu,h,\a)$ of $fS^1$, restrict $h$ to the
closed invariant subspace $V_0=\overline{\operatorname{span}}\nu(fS^1)$.
Restrict each $\a(x)$ to $V_0$, and let $K$ be the weak-star closure
of the resulting bounded image in $V_0^*$. The map
\[
 K\longrightarrow\R^{S^1},\qquad
        \psi\longmapsto\big(\psi(\nu(ft))\big)_{t\in S^1}
\]
is continuous and injective because $\nu(fS^1)$ spans a dense subspace.
On the dense image of $X$ it has coordinates $f(tx)$, so its compact
image is $X_f$. Equivariance makes it an $S$-isomorphism
(Remark~\ref{r:cycl-comes}). The restricted co-representation has the
same continuity as $h$ and $V_0\in\K$.

(3) By Theorem~\ref{t:Bomba}(1), weak approximability makes $X_f$ a
WAP, HNS or tame system, respectively. Hence the orbit $\tilde f S^1$
of its generating function is relatively weakly compact, fragmented or
tame, respectively (see \S\ref{s:FUNCTIONS}). Theorem~\ref{t:general}
represents this orbit, which separates points of $X_f$ by
Remark~\ref{r:cycl-comes}(2). Strong approximability also makes the
action on $X_f$ jointly continuous, since $X_f$ embeds in a product of
systems with jointly continuous actions. In this case apply
Theorem~\ref{t:general}(a). The reverse implications follow from the
definitions.
\end{proof}

\sk
\begin{thm} \label{t:general} \emph{(Small families and Banach representations)}
Let $S$ be a semitopological semigroup acting separately continuously
on a compact space $X$, and let $F\subset C(X)$ be norm bounded and
$S$-invariant. In the sense of Definition~\ref{d:dualities},
\ben
\item $F$ is weakly Rosenthal representable iff it is tame on $X$.
\item $F$ is weakly Asplund representable iff it is fragmented on $X$.
\item $F$ is weakly reflexively representable iff it is relatively
weakly compact in $C(X)$, equivalently iff it has the DLP on $X$.
\een
In each case the following assertions hold.
\begin{itemize}
\item[(a)] $h$ can be chosen strongly continuous iff $F\subseteq\RUC(X)$.
\item[(b)] $V$ can be chosen separable iff $F$ is norm separable.
\item[(c)] If $S=G$ is a group, $h(G)\subseteq\Is(V)$.
\end{itemize}
The same construction gives (a) and (b) simultaneously. In particular,
joint continuity of the action suffices in (a), and metrizability of $X$ in (b).
\end{thm}

\begin{proof}
For the construction, put $L=C(X)$. By Theorem~\ref{f:sub-fr} and
Proposition~\ref{p:from X to B*}, a tame or fragmented family on $X$
is, respectively, a tame or Asplund subset of $L$. In the reflexive case
use Fact~\ref{f:GrothDLP}. Apply the construction of Lemma~\ref{l:DFJP}
to $A=F$, with $V$, $N$ and $j\colon V\hookrightarrow C(X)$ as there.

For each $s\in S$, the translation $v\mapsto vs$, $(vs)(x)=v(sx)$,
is a linear contraction of $C(X)$. It carries $W$ into $W$ and $B_L$
into $B_L$, hence $M_n$ into $M_n$ for every $n$. Thus
$\|vs\|_n\le\|v\|_n$ and $N(vs)\le N(v)$. The restrictions define
a co-homomorphism $h\colon S\to\Theta(V)$. Set
\[
   \nu(f)=f\in B_V,\qquad \a(x)=j^*\delta_x .
\]
These maps are equivariant, $\a$ is weak-star continuous, and
$\langle\nu(f),\a(x)\rangle=f(x)$. For a group, the contractions
$h(g)$ and $h(g^{-1})$ are inverses, giving (c).

We verify weak operator continuity. For each $x\in X$ the dual orbit
$s\mapsto h(s)^*\a(x)=\a(sx)$ is weak-star continuous by separate
continuity of the action. Put $Y=\a(X)$. In all three cases $V$ is a
Rosenthal space. Since $Y$ is weak-star compact, Haydon's theorem
(Theorem~\ref{f:RosFr}(5)) gives
\[
  j^*(P(X))=\overline{\co}^{\,w^*}(Y)=\overline{\co}^{\,\|\cdot\|}(Y).
\]
The first equality follows by taking the weak-star closed convex hull
of the point masses in $P(X)$. The probabilities span $C(X)^*$, and
$j^*(C(X)^*)$ is norm dense in $V^*$ by Lemma~\ref{l:DFJP}.
Consequently $\operatorname{span}Y$ is norm dense in $V^*$. For each
$v\in V$ the functions $s\mapsto z(vs)$ are continuous for
$z\in\operatorname{span}Y$. Norm approximation of $z$ is uniform in
$s$ because $N(vs)\le N(v)$, so the same holds for every $z\in V^*$.

For (a) and (b), observe that $j(V)\subseteq L_0:=
\overline{\operatorname{span}}F$. Indeed, by \eqref{F0} every point
of $j(B_V)$ is within $2^{-n}$ of $2^nW$ for every $n$.
If $F\subseteq\RUC(X)$ then $L_0\subseteq\RUC(X)$. For $v\in V$
the map $s\mapsto vs$ is therefore continuous in the supremum norm,
hence in each gauge. The estimate
$\sum_{n>k}\|vs-vt\|_n^2\le 4\sum_{n>k}\|v\|_n^2$
gives continuity in $N$. If $F$ is norm separable, the diagonal
embedding of Lemma~\ref{l:DFJP} takes values in the separable
$\ell_2$-sum of the spaces $(L_0,\|\cdot\|_n)$.

Conversely, given an $F$-representation, the bounded linear operator
$T\colon V\to C(X)$, $T(v)(x)=\langle v,\a(x)\rangle$, takes the bounded
set $\nu(F)$ onto $F$. Thus separability of $V$ implies norm
separability of $F$, and strong continuity of $h$ gives
$F\subseteq\RUC(X)$ by Lemma~\ref{comesEb}(ii), after rescaling.
For reflexive $V$ this operator gives relative weak
compactness. For Asplund $V$, evaluations by any bounded set of vectors
form a fragmented family on every bounded weak-star dual ball by
Fact~\ref{f:Asp}(4) and rescaling. Pulling back along $\a$ gives
fragmentability of $F$. For Rosenthal $V$ the corresponding family on
the dual ball is tame by Theorem~\ref{f:RosFr}. An independent sequence
in its pullback would have the same finite patterns on $\a(X)$, so $F$
is tame. See also \cite[Theorem~3.11]{GM-Event-tame16}.
\end{proof}

\begin{remark} \label{GenerRayn} \
\ben
\item For the trivial action, Theorem~\ref{t:ReflDuality} below
gives Raynaud's factorization of bounded separately continuous
pairings, after rescaling \cite[Proposition~1.1]{Rayn}.
\item Suppose $\|f\|_\infty\le1$ for every $f\in F$. In
Theorem~\ref{t:general} we can realize both factors in their respective
unit balls by the normalization of Lima, Nygaard and Oja
\cite[Lemma~1.1]{LNO}. Take $L=C(X)$ and let $W$ be the norm-closed
absolutely convex hull of $F$ in $B_L$. In \eqref{bLNO} use
\[
 K_n=a^{n/2}W+a^{-n/2}B_L,\qquad n\ge1,
 \qquad \sum_{n=1}^{\infty}\frac{a^n}{(a^n+1)^2}=1,
\]
where $a>1$ is the unique solution of this equation. For the gauges of
$K_n$, a point of $W$ has $n$th gauge at most
$(a^{n/2}+a^{-n/2})^{-1}$, since it belongs also to $B_L$.
Conversely, $K_n\subseteq(a^{n/2}+a^{-n/2})B_L$ gives
$\|v\|_n\ge\|v\|_\infty/(a^{n/2}+a^{-n/2})$. Summing squares gives
$W\subseteq j(B_V)\subseteq B_L$, in particular $\|j\|\le1$.

The closed hull has the same smallness property as the absolutely convex
hull by Corollary~\ref{l:use}. The proof of Theorem~\ref{t:general}
applies with these gauges, since translations preserve $W$ and $B_L$.
In \eqref{diag1} we now have $\nu(F)\subseteq B_V$ and $\a(X)\subseteq B_{V^*}$.
For the unit-ball conclusion in the revised proof of
\cite[Theorem~4.5]{Me-FRepres03}, the parameter is the root specified
above. See also \cite{Mikkor06}.
\een
\end{remark}

\sk

\begin{thm} \label{t:ReflDuality} \cite[Theorem~4.5]{Me-FRepres03}
Let $Y$ and $X$ be compact spaces, and let $w\colon Y\times X\to[-1,1]$
be separately continuous. There exist a reflexive space $V$ and weakly
continuous maps $\nu\colon Y\to B_V$ and $\a\colon X\to B_{V^*}$ for which the diagram
\[
 \xymatrix{Y\times X \ar[d]_{\nu\times\a} \ar[r]^{w}
 & [-1,1]\ar@{=}[d]\\
 B_V\times B_{V^*}\ar[r]_{\langle\cdot,\cdot\rangle} & [-1,1]}
\]
commutes. Suppose also that a semitopological semigroup $S$ acts
separately continuously on $Y$ from the right and on $X$ from the left,
with $w(ys,x)=w(y,sx)$. The maps can then be chosen $S$-equivariant for
a weakly continuous co-homomorphism $h\colon S\to\Theta(V)$. If the
action on $X$ is jointly continuous, $h$ can be chosen strongly continuous.
\end{thm}
\begin{proof}
Put $\gamma(y)(x)=w(y,x)$. The map $\gamma\colon Y\to C(X)$ is
pointwise continuous. Its image $F$ is bounded and pointwise compact,
hence weakly compact by Fact~\ref{f:GrothDLP}(2). The weak and pointwise
topologies agree on $F$ by compactness, so $\gamma$ is weakly continuous.

In the equivariant case $\gamma(ys)=\gamma(y)s$. The case without actions uses $S=\{e\}$.
Apply Theorem~\ref{t:general}(3) with Remark~\ref{GenerRayn}(2).
The inclusion $j$ is weakly continuous and injective on the weakly compact
ball $B_V$. Its inverse on $j(B_V)$ is therefore weakly continuous.
Since $F\subseteq j(B_V)$, the map $\nu=j^{-1}\gamma$ is weakly continuous.
Also $\a(x)=j^*\delta_x$ is weakly continuous since $V$ is reflexive.
These maps give the claimed pairing and equivariance. The strong version
follows from Theorem~\ref{t:general}(a).
\end{proof}

\sk
\begin{lem} \label{l:JointContDual}
If the pairing $w$ in Theorem~\ref{t:ReflDuality} is jointly continuous,
both $\nu\colon Y\to B_V$ and $\a\colon X\to B_{V^*}$ can be chosen
norm continuous. See \cite[Remark~5.4(iii), published version]{Me-FRepres03}.
\end{lem}
\begin{proof}
Use Remark~\ref{GenerRayn}(2). By compactness and joint continuity,
$\gamma\colon Y\to C(X)$ is norm continuous and $F=\gamma(Y)$ is
equicontinuous. Since $\gamma(y)-\gamma(y')\in 2W$, we have
$\|\gamma(y)-\gamma(y')\|_n\le 2a^{-n/2}$. The summable majorant
for the squares and continuity in each gauge give norm continuity of $\nu$.

For $\a$, put $\rho_F(x,x')=\sup_{f\in F}|f(x)-f(x')|$.
The same supremum is obtained over $W$. Since $j(B_V)\subseteq K_n$,
\[
\|\a(x)-\a(x')\|=\sup_{v\in B_V}|j(v)(x)-j(v)(x')|
\le a^{n/2}\rho_F(x,x')+2a^{-n/2}.
\]
First take $n$ large and then use equicontinuity of $F$.
Compare Exercise~\ref{ex:DFJP-distance}.
\end{proof}

\sk
We now pass from the representation of a family to a proper
representation of the system.

\sk
\begin{thm} \label{t:WRN} \cite[Theorem~3.12]{GM-Event-tame16}
Let $X$ be a compact $S$-space with a separately continuous action.
In each of the following criteria $F\subset C(X)$ is required to be
norm bounded, $S$-invariant and point-separating.
\ben
\item $(S,X)$ is weakly Rosenthal representable iff there exists such a
family $F$ which is tame on $X$.
\item $(S,X)$ is weakly Asplund representable iff there exists such a
family $F$ which is fragmented on $X$.
\item $(S,X)$ is weakly reflexively representable iff there exists such
a family $F$ with the DLP on $X$, equivalently with $\cls_p(F)\subset C(X)$.
\een
For a jointly continuous action the representations may be chosen
strongly continuous.
\end{thm}
\begin{proof}
Apply Theorem~\ref{t:general} to a family $F$ as in the statement.
Since $F$ separates points, $\a$ embeds the compact space $X$.
Conversely, for a proper representation take $F=T(B_V)$ with
$T(v)(x)=\langle v,\a(x)\rangle$. This family separates points and is
invariant because $T(vs)=T(v)s$. The last paragraph of the proof of
Theorem~\ref{t:general} gives the corresponding smallness property.
\end{proof}

For the trivial action, Theorem~\ref{t:WRN} gives the criteria for WRN,
RN and Eberlein compacta. In the Eberlein case, $X$ is Eberlein iff
there is a norm bounded, pointwise compact family in $C(X)$ separating
its points. Indeed, on a bounded weakly compact family the pointwise and
weak topologies agree, and Fact~\ref{f:GrothDLP}(2) gives the converse.
For the RN case see Namioka \cite{Nam}. For applications of the WRN
criterion see \cite{Mart-Cerv,AMP}.

\begin{remark}\label{r:tame-lcs}
There is also a representation theorem on tame locally convex spaces,
the locally convex analogues of Rosenthal Banach spaces. A compact
$G$-system with jointly continuous action is tame iff it has a proper
representation on a tame locally convex space
\cite[Theorems~11.4 and~11.5]{KomMe1}. For the corresponding
factorization of tame operators through Rosenthal Banach spaces see
\cite{KomMe1}.
\end{remark}

\sk
\section{Tame, Asplund and  WAP functions and their Banach representations}
\label{s:FUNCTIONS}

Let $K$ be a compact $S$-space with a separately continuous action
and $f\in C(K)$. We use the notation of Remark~\ref{r:univ}(3).
The following criteria concern the orbit $fS$. To represent $f$ itself
we use $fS^1=fS\cup\{f\}$.

\begin{defin} \label{d:AspFunct}
	We say that $f$ is an
	\textit{Asplund function} if one of the following equivalent conditions is satisfied:
	\begin{enumerate}
        \item $fS^1$ is weakly Asplund representable in the sense of Definition~\ref{d:dualities};
		\item $fS$ is a fragmented family of functions for $K$.
		\item the pseudometric space $(K,\rho_A)$ is separable for every countable (equivalently, norm separable) subfamily $A$ of $fS$,
		where
		$$
\rho_A(x_1,x_2):=\sup_{g\in A}|g(x_1)-g(x_2)|.
		$$
\item The pointwise closure $\operatorname{cl}_p(A)$ in $\R^K$ is
metrizable for every countable (equivalently, norm separable)
subfamily $A$ of $fS$.
		\item $fS$ is an Asplund subset in the Banach space $C(K)$.
	\end{enumerate}

We write $f\in\Asp_{s.c}(K)$. If the action is jointly continuous
we simply write $f\in\Asp(K)$.
\end{defin}

\begin{defin} \label{d:TameFunct}
 We say that $f \in C(K)$ is a {\it tame function} if one of the following equivalent conditions is satisfied:
	\begin{enumerate}
        \item $fS^1$ is weakly Rosenthal representable in the sense of Definition~\ref{d:dualities};
		\item $fS$ is a tame family of functions for $K$.
		\item $fS$ is an eventually fragmented family for $K$.
\item $\cls_p(fS) \subset \F(K)$ (i.e., $fS$ is a Rosenthal family for $K$).
		\item $fS$ is a tame subset in the Banach space $C(K)$.
	\end{enumerate}
We write $f\in\Tame_{s.c}(K)$. If the action is jointly continuous
we simply write $f\in\Tame(K)$.
\end{defin}
\begin{proof}
In both definitions (1) and (2) are equivalent by
Theorem~\ref{t:general} applied to $fS^1$. Adjoining the single
continuous function $f$ preserves fragmentation and tameness.

For Asplund functions use Lemma~\ref{NamiokaDuality2} for (2)--(4)
and Proposition~\ref{p:from X to B*}(1) for (5). A norm-dense subset
of $A$ gives the same pseudometric and pointwise closure.
See \cite[Definition~7.9]{Me-FRepres03} and
\cite[Theorem~4.5]{GM-Event-tame16}. For tame functions use
Theorem~\ref{f:sub-fr} and Proposition~\ref{p:from X to B*}(2)
(see also \cite[Theorem~4.8]{GM-Event-tame16}).
\end{proof}
\begin{defin} \label{d:HNS+tame}
	Let $K$ be a compact $S$-space. We say that the dynamical $S$-system $K$ is:
	\begin{enumerate}
		\item Tame if every $f \in C(K)$ is a tame function (i.e., if $\Tame_{s.c}(K)=C(K)$).
		\item HNS if every $f \in C(K)$ is an Asplund function (i.e., if $\Asp_{s.c}(K)=C(K)$).
	\end{enumerate}
\end{defin}

\begin{defin} \label{d:AspTameComes}
Let $X$ be an $S$-space with a separately continuous action.
We write $f\in\Asp_{s.c}(X)$ if $f$ comes from a separately continuous
compact HNS system, and $f\in\Asp(X)$ if the compact HNS system
can be chosen jointly continuous. Similarly, using compact tame
systems, we define $\Tame_{s.c}(X)$ and $\Tame(X)$.
Thus, for example, $f\in\Asp(X)$ iff
$f=F\circ\nu$ for some $S$-compactification $\nu\colon X\to K$
with jointly continuous action and $F\in\Asp(K)$.
\end{defin}

For compact $X$, the separately continuous classes agree with the orbit
criteria of Definitions~\ref{d:AspFunct} and~\ref{d:TameFunct}.
Indeed, pulling back from a factor preserves fragmentation and eventual
fragmentation. Conversely, the family $\widehat e S^1$ on the cyclic
factor $X_f$ pulls back to $fS^1$. If $fS$ is fragmented, so is
$\widehat e S^1$ by Lemma~\ref{r:fr1}(1). For eventual fragmentation apply
the same lemma to the fragmented subsequence. Since $\widehat e S^1$
separates points, Theorem~\ref{t:WRN} gives a proper weakly continuous
Asplund (respectively, Rosenthal) representation of $X_f$. Hence $X_f$
is HNS (respectively, tame) by Theorems~\ref{t:F-semig} and~\ref{t:tame2}.
If the action on $X$ is jointly continuous, then $f\in\RUC(X)$ and
the action on $X_f$ is jointly continuous by Lemma~\ref{l:classes}.
The orbit criteria then characterize $\Asp(X)$ and $\Tame(X)$ as well.

\begin{remark} \label{r:sc-joint-classes}
\ben
\item The HNS and tame classes are preserved by factors
(Lemmas~\ref{l:HNS-prop}(1) and~\ref{l:both}(1)). Hence by
Lemma~\ref{l:classes}(1), for every $S$-space $X$ we have
\[
 \Asp(X)=\Asp_{s.c}(X)\cap\RUC(X),\qquad
 \Tame(X)=\Tame_{s.c}(X)\cap\RUC(X).
\]
As in Definition~\ref{d:WAP}, we always use $\WAP(X)$ for the
weak orbit condition. The functions coming from jointly continuous
compact WAP systems form $\WAP(X)\cap\RUC(X)$. For a topological
monoid with $\WAP(S)\not\subseteq\RUC(S)$ see the example on
p.~\pageref{ex:WAP-not-RUC}.
\item If $G$ is a {\accent20 C}ech-complete topological group acting separately
continuously on $X$, or if $X$ is a compact $S$-space with a jointly
continuous action, the two versions of each class coincide
(Lemma~\ref{l:classes}(2)--(3)). In the group case
Remark~\ref{r:comp}(1) applies to the compact target.
\item For every topological group $G$ we have
\[
 \WAP(G)\subseteq\Asp(G)\subseteq\RUC(G)\cap\LUC(G),\qquad
 \Asp_{s.c}(G)\subseteq\LUC(G).
\]
See Theorem~\ref{forasplf} and its proof, and Theorem~\ref{l:inclusions}.
For the LUC assertion for weakly continuous Asplund co-representations
see \cite[Proposition~8.9]{Me-FRepres03}.
\een
\end{remark}

\sk
For the equivalence with the original definition of HNS in terms
of nonsensitivity see Section~\ref{s:HNS} below. See also
\cite{GM-hns06} for continuous group actions and
\cite[Lemma~4.4 and Theorem~4.6]{GM-Event-tame16} for monoids.
For tame systems see Chapter~\ref{s:Rostame}.

\sk
\begin{lem}\label{l:small-inclusions}
For functions we have
\[
 \AP(X)\subseteq\WAP(X)\subseteq\Asp_{s.c}(X)\subseteq\Tame_{s.c}(X),
 \qquad
 \WAP(X)\cap\RUC(X)\subseteq\Asp(X)\subseteq\Tame(X).
\]
For compact systems we have
$\AP\subseteq\WAP\subseteq\mathrm{HNS}\subseteq\mathrm{Tame}$.

\end{lem}
\begin{proof}
Every weakly compact subset of $C(K)$ is an Asplund set by
Lemma~\ref{l:wcompAsps}, and every fragmented family is eventually
fragmented. This gives the inclusions for compact systems. For arbitrary
$X$, every WAP function comes from its WAP compactification (see the
discussion following Definition~\ref{d:WAP}), and every HNS compactification
is tame. For the second chain use Remark~\ref{r:sc-joint-classes}(1).
\end{proof}

\begin{thm} \label{t:FunctRepr}
Let $X$ be a compact $S$-space with a separately continuous action
and let $f\in C(X)$. Consider representations of the form
\[
 f(x)=\langle v,\a(x)\rangle\qquad(x\in X),
\]
where $(h,\a)$ is a weakly continuous representation of $(S,X)$
on a Banach space $V$ and $v\in V$. Such a representation exists
\ben
\item on a Rosenthal space iff $f\in\Tame_{s.c}(X)$,
\item on an Asplund space iff $f\in\Asp_{s.c}(X)$,
\item on a reflexive space iff $f\in\WAP(X)$.
\een
In each case $h$ can be chosen strongly continuous iff $f\in\RUC(X)$,
and $V$ can be chosen separable iff $fS$ is norm separable.
Thus the strong versions correspond to $\Tame(X)$, $\Asp(X)$
and $\WAP(X)\cap\RUC(X)$, respectively.
\end{thm}
\begin{proof}
Apply Theorem~\ref{t:general} to $fS^1$ and take $v=\nu(f)$.
If $f\in\RUC(X)$, then $ft\in\RUC(X)$ for every $t\in S$,
since $(ft)s=f(ts)$. Adjoining $f$ does not affect norm separability.

Conversely, the restriction operator $T(u)(x)=\langle u,\a(x)\rangle$
maps $vS$ onto $fS$. As in the last paragraph of the proof of
Theorem~\ref{t:general}, the image of this bounded orbit is tame,
fragmented or relatively weakly compact, respectively. If $V$ is
separable then $fS$ is norm separable, and if $h$ is strongly
continuous then $f\in\RUC(X)$ by Lemma~\ref{comesEb}(ii) after rescaling.
For monoids see \cite[Theorem~7.4(1),(3), arXiv version]{GM-AffComp13}.
\end{proof}

\sk
\begin{thm} \label{t:APcriterion}
Let $X$ be a compact $S$-space. Then $f \in AP(X)$ if and only if there exist: a weakly %
continuous representation $(h,\a)$
of $(S,X)$ on a reflexive Banach space $V$, with norm-continuous $\a \colon X \to V^*$, and an almost periodic  vector $v \in V$, such that
$f(x)= \langle v, \a(x)
\rangle \ \ \  \forall \ x \in X.$
Moreover, $h$ can be chosen strongly continuous.
\end{thm}
\begin{proof}
Let $f\in AP(X)$ and rescale so that $\|f\|_\infty\le 1$.
Then $Y=\overline{fS^1}^{\,\|\cdot\|_\infty}$ is compact in $C(X)$.
On $Y$ the norm and pointwise topologies agree. The right action on $Y$
is separately continuous since translations are contractions and
$s\mapsto y(sx)$ is continuous for every $y\in Y$ and $x\in X$.
Evaluation $w(y,x)=y(x)$ is jointly continuous for the norm topology
on $Y$ and satisfies $w(ys,x)=w(y,sx)$. Lemma~\ref{l:JointContDual}
gives an equivariant factorization with both maps norm continuous.
Take $v=\nu(f)$. Its orbit is contained in the norm compact set $\nu(Y)$,
and $f(x)=\langle v,\a(x)\rangle$. To obtain strong continuity, restrict
$h$ to the closed invariant subspace $V_0=\overline{\operatorname{span}}(vS^1)$
and compose $\a$ with restriction to $V_0^*$. The weak and norm
topologies agree on the norm compact closure of $vS^1$, so $s\mapsto vs$
is norm continuous. The same holds for $s\mapsto v(ts)$ for each $t\in S$,
and contractivity extends norm continuity of the orbit maps to all of $V_0$.
This closed subspace is reflexive, and the restricted dual map is norm
continuous. Conversely, the bounded operator
$T(u)(x)=\langle u,\a(x)\rangle$ sends $vS$ onto $fS$, proving
$f\in AP(X)$. See also \cite[Remark~5.4(iii), published version]{Me-FRepres03}.
\end{proof}

\begin{remark}\label{r:group-isometries}
For a semitopological group $G$, every unital co-homomorphism
$h\colon G\to\Theta(V)$ satisfies $h(G)\subseteq\Is(V)$.

For the WAP representation in Theorem~\ref{t:FunctRepr}(3),
see \cite[Theorem~4.6]{Me-FRepres03}. Theorem~5.1 of the same paper
gives the matrix-coefficient formulation for semitopological monoids.
\end{remark}

\begin{prop} \label{p:FunR=Appr}
Let $S$ be a semitopological semigroup and $\K$ a nonempty class of
Banach spaces closed under countable $l_2$-sums.
Denote by $\Gamma_0$ and $\Gamma$ the classes of compact
$\K$-representable and $\K$-approximable $S$-systems, respectively
(Definition~\ref{d:repr}). Let $X$ be a (not necessarily compact)
$S$-space with a separately continuous action. In the notation of
Definition~\ref{d:coming1} we have
\ben
\item $\Gamma_0(X)=\Gamma(X)$.
\item $\Gamma(X)$ is a closed unital $S$-subalgebra of $C(X)$.
\item If $X$ is compact, then $X$ is $\K$-approximable iff
$\Gamma(X)=C(X)$ iff $\Gamma(X)$ separates the points of $X$.
\een
The same assertions hold for weakly $\K$-representable and weakly
$\K$-approximable systems, respectively. For the group and Hilbert
space case see \cite[Lemma~3.2 and Proposition~3.5]{Me-Hilb08}.
\end{prop}
\begin{proof}
(1) The class $\Gamma_0$ is closed under closed subsystems and, by the
$l_2$-sum construction of Lemma~\ref{l:sum}, under countable products.
If $Y\in\Gamma$ is embedded in a product of $\K$-representable
$S$-spaces, the projection of $Y$ onto each coordinate belongs to $\Gamma_0$.
Now apply Lemma~\ref{l:subclass}.

(2) The class $\Gamma$ is suppable. Apply Remark~\ref{r:univ}(1).

(3) If $X\in\Gamma$, the identity compactification gives $\Gamma(X)=C(X)$.
Conversely, if $\Gamma(X)$ separates points, the universal
$\Gamma$-compactification of $X$ is an embedding, hence an isomorphism
by compactness. The same proof works for weak representations.
\end{proof}

\sk
\nt\textbf{Remark.}\enspace
For the left regular action of a compact group $G$, a Hilbert
representation of the orbit $fG$ in the sense of Definition~\ref{d:dualities}
gives $f(g)=\langle\nu(f),g\a(e)\rangle$, so $f\in B(G)$
(Definition~\ref{d:Fourier}). The functions coming from Hilbert
representable compactifications form the uniform closure
$\Hilb(G)=\overline{B(G)}$ (Theorem~\ref{t:closure}).
Already for the circle group we have $B(\T)\subsetneq\Hilb(\T)=C(\T)$
(see the discussion following Definition~\ref{d:Fourier}).

\sk
\begin{thm} \label{t:Bomba} (Representation theorem for actions)

Let $X$ be a compact $S$-system with a separately continuous action
(cf.~\cite[Theorem~3.6 and Remark~3.7]{GM-Event-tame16} for monoids).
	\begin{enumerate}
		\item $(S,X)$ is a tame (HNS, WAP) system if and only if $(S,X)$ is weakly Rosenthal (Asplund, reflexive) approximable.
		\item If $X$ is a compact \textbf{metrizable} $S$-space then $(S,X)$ is a tame (HNS, WAP) system if and only if $(S,X)$ is weakly Rosenthal (Asplund, reflexive) representable.
	\end{enumerate}

	\begin{itemize}
\item[(a)] If the action on $X$ is jointly continuous, each
co-representation in (1) and the single co-representation in (2)
can be chosen strongly continuous.
		\item [(b)]  In (2)
		moreover, the corresponding Banach space $V$ can be assumed to be separable.
		\item [(c)]	If $S=G$ is a group then we have $h \colon G \to \Is(V)$.
	\end{itemize}
\end{thm}
\begin{proof}
For (1), apply Theorem~\ref{t:FunctRepr} to all $f\in C(X)$.
Conversely, the compact images of the representing maps are tame
or HNS in the Rosenthal or Asplund case, respectively, by restriction
of the dual actions (Theorems~\ref{t:tame2} and~\ref{t:F-semig}).
In the reflexive case the evaluation functions are WAP by
Lemma~\ref{comesEb}(iv), after rescaling, and separate points.
Use the Stone--Weierstrass theorem and the fact that WAP functions
form a closed unital algebra. All three classes of systems are closed
under products and closed subsystems.

For (2) apply Proposition~\ref{Appr=Repr}(1). In its countable
sum construction we can use the representations from (1) above.
Each summand can be chosen separable by Theorem~\ref{t:FunctRepr},
since $C(X)$ is separable. For jointly continuous actions we have
$C(X)=\RUC(X)$, giving (a). Part (c) follows from
Remark~\ref{r:group-isometries}.
\end{proof}

\sk

\begin{thm} \label{t:matTame} (Matrix coefficients of tame, Asplund and WAP functions)
Let $S$ be a semitopological semigroup and $f\in C(S)$. The following
conditions are equivalent (for monoids see
\cite[Theorem~7.4(2),(3), arXiv version]{GM-AffComp13}).
\begin{itemize}
\item[(a)] $f\in\Tame_{s.c}(S)$.
\item[(b)] $f$ is a matrix coefficient of a weakly continuous
co-representation of $S$ on a Rosenthal space. That is, there exist
a Rosenthal space $V$, a weakly continuous co-homomorphism
$h\colon S\to\Theta(V)$, $v\in V$ and $\psi\in V^*$ such that
$f(s)=\langle vs,\psi\rangle$ for every $s\in S$.
\end{itemize}
In this case $h$ can be chosen strongly continuous iff $f\in\RUC(S)$,
or, equivalently, iff $f\in\Tame(S)$. If $S=G$ is a group, then
$h(G)\subseteq\Is(V)$ in either case.

The same assertions hold for
\begin{itemize}
\item[(i)] $\Asp_{s.c}(S)$ and $\Asp(S)$ with Asplund spaces,
\item[(ii)] $\WAP(S)$ and $\WAP(S)\cap\RUC(S)$ with reflexive spaces.
	\end{itemize}

\end{thm}
\begin{proof}

(a) $\Rightarrow$ (b). Write $f=F\circ\nu$, where $\nu\colon S\to K$
is a compactification with a separately continuous tame action and
$F\in C(K)$. If $f\in\RUC(S)$, we can take the action on $K$ to be
jointly continuous by Lemma~\ref{l:classes}(1).

For a monoid put $x_0=\nu(e)$. Otherwise adjoin an isolated point
$x_0$ to $K$, put $sx_0=\nu(s)$ and extend $F$ by $F(x_0)=0$.
Equivariance and continuity of $\nu$ give the action law and the
required continuity at $x_0$. This extension preserves fragmentation
and eventual fragmentation of orbit families since $x_0$ is isolated.
It also preserves relative weak compactness, since the extra scalar
coordinate is bounded.

By Theorem~\ref{t:FunctRepr} we have $F(x)=\langle v,\a(x)\rangle$
for a weakly continuous Rosenthal representation $(h,\a)$, which
can be chosen strongly continuous in the joint case. Thus, putting
$\psi=\a(x_0)$, we get
\[
 f(s)=F(sx_0)=\langle v,s\psi\rangle=\langle vs,\psi\rangle.
\]

(b) $\Rightarrow$ (a). The dual action on the weak-star compact space
$K=\operatorname{cl}_{w^*}(S\psi)$ is separately continuous and the
inclusion $K\hookrightarrow V^*$ is a proper weakly continuous
representation. Hence $K$ is tame by Theorem~\ref{t:Bomba}.
Now $f$ comes from $s\mapsto s\psi$ via evaluation at $v$.
If $h$ is strongly continuous, then $f\in\RUC(S)$ by
Lemma~\ref{introversion}(3).

The same proof applies to (i) and (ii). For a group the operators
$h(g)$ and $h(g^{-1})$ are mutually inverse contractions.
\end{proof}

\nt\textbf{Example.}\enspace
\phantomsection\label{ex:Asp-sc-group}
Even for a countable metrizable topological group $G$ we may have
$\Asp_{s.c}(G)\not\subseteq\RUC(G)$.
Let $X$ be the disjoint union of two convergent sequences
$a_n\to a$ and $b_n\to b$, including their limits. Let
$D=\{a_n,b_n:n\in\N\}$ and let $G$ be the group of all permutations
of $D$ with finite support, with the topology of pointwise convergence
on the discrete space $D$. Extend each permutation to $X$ by fixing
$a$ and $b$. Every translation is a homeomorphism and all point
stabilizers are open. Thus the action is separately continuous.
Since $Ga_1=D$, the orbit map $g\mapsto ga_1$ is a compactification.
The space $X$ is scattered, so every family of maps on $X$ is
fragmented. In particular, $(G,X)$ is HNS.

Let $F$ be the characteristic function of the clopen set
$\{a\}\cup\{a_n:n\in\N\}$. Then $f(g):=F(ga_1)$ belongs to
$\Asp_{s.c}(G)$. The transpositions $g_n=(a_n\ b_n)$ converge to $e$.
The action is not jointly continuous at $(e,a)$, since
$(g_n,a_n)\to(e,a)$ while $g_na_n=b_n\to b$.
Choose $t_n\in G$ with $t_na_1=a_n$. Then $f(g_nt_n)=0$ and $f(t_n)=1$.
Hence $f\notin\RUC(G)$. In particular, both inclusions
$\Asp(G)\subseteq\Asp_{s.c}(G)$ and
$\Tame(G)\subseteq\Tame_{s.c}(G)$ can be strict.

\begin{thm}\label{t:AP-matrix}
(Matrix coefficients of AP functions)

	Let $S$ be a semitopological semigroup and $f \in C(S)$.
	Then TFAE:
	\begin{enumerate}
		\item $f \in AP(S)$;
		\item
		$f=m_{v,\psi}$ is a matrix coefficient of a
		w-continuous co-representation $h \colon S \to \Theta(V)$ on a reflexive space $V$ with AP vectors $v \in V, \psi \in V^*$.
		\item
		$f=m_{v,\psi}$ is a matrix coefficient of a
		w-continuous co-representation $h \colon S \to \Theta(V)$ on a reflexive space $V$ with AP vector $v \in V$ and some $\psi \in V^*$.
	\end{enumerate}
\end{thm}
\begin{proof}
(1) $\Rightarrow$ (2). Pass to $S^1$, taking $\widetilde f=f$ if $S$ is
a monoid and extending $f$ by $\widetilde f(e)=0$ at an adjoined isolated
identity. Then $\widetilde f\in\AP(S^1)$. Indeed, in the latter case
the translate $\widetilde f s$, $s\in S$, has coordinates $(fs,f(s))$
in $C(S)\oplus\R$. These pairs form a relatively norm compact family,
and the identity translate adds only $\widetilde f$.

Let $u\colon S^1\to K$ be the AP compactification, put $x_0=u(e)$ and
write $\widetilde f=F\circ u$ with $F\in\AP(K)$ (see the discussion
following Definition~\ref{d:WAP}). By Theorem~\ref{t:APcriterion},
$F(x)=\langle v,\a(x)\rangle$ with $v$ an AP vector and $\a$ norm
continuous. Put $\psi=\a(x_0)$. For $s\in S$ we have
\[
 f(s)=F(sx_0)=\langle vs,\psi\rangle,\qquad s\psi=\a(sx_0)\in\a(K).
\]
Since $\a(K)$ is norm compact, $\psi$ is AP for the dual action.
Restriction of the co-representation to $S$ gives (2).

The implication (2) $\Rightarrow$ (3) is immediate, and
(3) $\Rightarrow$ (1) follows from Lemma~\ref{introversion}(5).
\end{proof}

\sk
\begin{prop} \label{p:tame-is-wruc2}
Let $S\times X\to X$ be a separately continuous action
(cf.~\cite[Proposition~7.5, arXiv version]{GM-AffComp13} for monoids).
	Then:
	\ben
\item $\Tame_{s.c}(X)\subseteq\mathrm{WRUC}(X)$.
	\item If $X$ is a compact tame (e.g., $\mathrm{HNS}$ or $\mathrm{WAP}$) system then $(S,X)$ is $\mathrm{WRUC}$.
	\een
\end{prop}
\begin{proof}
(1) Write $f=F\circ\nu$ with $\nu\colon X\to Y$ a separately
continuous tame compactification. By Theorem~\ref{t:FunctRepr},
$F(y)=\langle v,\a(y)\rangle$ for a weakly continuous Rosenthal
representation $(h,\a)$ of $(S,Y)$. Apply Lemma~\ref{comesEb}(iii)
to $(h,\a\circ\nu)$, rescaling $\a$ and $v$ if necessary.

(2) For a compact tame system, $\Tame_{s.c}(X)=C(X)$. Apply (1).
\end{proof}

\begin{cor}\label{c:tame-probabilities}
For every compact tame $S$-system $X$, the induced action
$S\times P(X)\to P(X)$ is separately continuous.
\end{cor}
\begin{proof}
Apply Proposition~\ref{p:tame-is-wruc2}(2) and Definition~\ref{d:admS}.
\end{proof}

\begin{remark} \label{drop-w-adm}
As observed in \cite[Remark~7.6, arXiv version]{GM-AffComp13}, one may
drop WRUC-compatibility in Theorems~7.7 and~7.11 and Corollary~7.12 of
\cite{Me-FRepres03}. For the strict Asplund duality of Theorem~7.7
there, apply Theorem~\ref{t:general}(2) to the bounded invariant
family of rows. Strictness makes the rows distinct and ensures that they
separate the points of $X$. For the single Asplund function in
there, apply Theorem~\ref{t:FunctRepr}(2) to the given function.
The system equivalence in Corollary~7.12 there is the HNS case of
Theorem~\ref{t:Bomba}(1). For the earlier group case of the matrix
coefficient theorem (Theorem~\ref{t:matTame}) see
\cite[Theorem~7.17]{Me-FRepres03} and \cite[Theorem~6.12]{GM-rose12}.
\end{remark}

\sk
\section{Reflexive and Hilbert representations and related results}

The following theorem collects the reflexive cases of the results in Section~\ref{s:FUNCTIONS}.

\begin{thm} \label{t:mywap} \cite{Me-FRepres03}
Let $G$ be a topological group. \ben
	\item
	Every wap function on a $G$-space $X$ comes from a reflexive
	representation. That is, $\WAP(X)$ $=Ref(X)$. Moreover, for every $G$
	the classes $Ref_{app}$ and WAP coincide.
	\item
	Every $f \in \WAP(G)$ is a matrix coefficient of a reflexive
	strongly (equivalently, weakly) continuous representation $h \colon G \to \Is(V)$.
	\item
	If $X$ is a compact metric $G$-space then it is wap if and only if
	$X$ is reflexively representable.
	\een
		\sk
For semitopological semigroups take weakly continuous
co-representations in $\Theta(V)$ (Theorems~\ref{t:Bomba}
and~\ref{t:matTame}(ii), cf.~\cite[Theorem~5.1]{Me-FRepres03} for monoids).
\end{thm}

\begin{thm} \label{f:sem-in-ref}
	\emph{(\cite{Sht} and \cite[Theorem 3.1]{Me-OperTop01})}
	Every compact semitopological semigroup $S$ can be embedded into
	$\Theta(V)=\E(V^*)$ for some reflexive $ V$.
\end{thm}
\begin{proof}
Since $S$ is a compact semitopological semigroup, $C(S)=\WAP(S)$.
By Theorem~\ref{t:matTame}(ii) weakly continuous reflexive
co-representations separate the points of $S$ since
their coefficients include every $f\in C(S)$. Taking their $l_2$-sum
and passing to the adjoints gives a weak-operator continuous
homomorphism into $\Theta(V)$ for a reflexive $V$
(Lemmas~\ref{l:sum} and~\ref{l:refl}). It is an embedding by compactness.
\end{proof}

Thus, compact semitopological semigroups $S$ can be
characterized as closed subsemigroups of $\E(V)$ for reflexive Banach spaces $V$.
By Theorem \ref{t:Srepr} analogous statements
(for admissible embeddings) hold for HNS and tame semigroups,
where the corresponding classes of Banach spaces are Asplund and Rosenthal spaces respectively.

\sk
The representation theorem gives a proof of the compact case of
Namioka's joint continuity theorem \cite[Theorem~1.2]{Na-jct}.
For game-theoretic proofs see Christensen \cite{Chri} and Saint Raymond \cite{Raym}.

\begin{thm} \label{t:NamJointCont} (Namioka's joint continuity theorem)

	Let $w\colon Y \times X  \to M$ be a separately continuous map, where $M$ is a metric space, $X$ and $Y$ are compact spaces. Then there exists a dense $G_{\delta}$ subset $D$ of $X$ such that $w$ is continuous at every point $(y,x) \in Y \times D$.
\end{thm}
\begin{proof}
First let $M=[-1,1]$. By Theorem~\ref{t:ReflDuality},
$w(y,x)=\langle\nu(y),\a(x)\rangle$, where $\nu(Y)\subseteq B_V$
and $\a\colon X\to B_{V^*}$ is weakly continuous for a reflexive $V$.
Thus $\a$ is norm-fragmented by Fact~\ref{f:Asp} and
Lemma~\ref{simple-fr}(2). By Lemma~\ref{l:fr-cont-1} it is norm
continuous at the points of a dense $G_\delta$ subset $D$ of $X$.
For $x\in D$ use
\[
 |w(y',x')-w(y,x)|\le \|\a(x')-\a(x)\|+|w(y',x)-w(y,x)|.
\]

For the reduction to scalars (cf.~\cite[p.~457]{Chri}), replace the
metric $d$ by $\min(d,1)$. Let $L\subseteq[0,1]^M$ be the compact
space of all $1$-Lipschitz functions. Apply the first part to
$((y,f),x)\mapsto f(w(y,x))$ on $(Y\times L)\times X$.
The Lipschitz bound gives continuity in $(y,f)$ for fixed $x$.
At each $(y,x)\in Y\times D$ joint continuity for all $f\in L$
is uniform in $f$ by compactness of $L$. Now
$d(u,v)=\sup_{f\in L}|f(u)-f(v)|$, as seen by taking $f=d(u,\cdot)$.
\end{proof}

\sk
\subsection{Hilbert representations}

\begin{thm} \label{t:Eucl}
	Let $G$ be a compact group.
	\ben
	\item
	Every Tychonoff $G$-space $X$  is Euclidean-approximable.
	\item
	Every Tychonoff separable metrizable $G$-space $X$ is Hilbert representable. %
	\een
\end{thm}
\begin{proof}
(1) Take a proper $G$-compactification $X\hookrightarrow Y$ by
Theorem~\ref{t:LC-Vries} (see also \cite{AV}). For $f\in C(Y)$ put
\[
 \a_f\colon Y\to L_2(G),\qquad \a_f(y)(g)=f(g^{-1}y),
\]
using normalized Haar measure. These maps are equivariant for the
left regular representation and norm continuous, even in $C(G)$,
by compactness of $G$. They separate points, since Haar measure
has full support. By the Peter--Weyl theorem\index{Theorem!Peter-Weyl}
the projections onto finite-dimensional invariant subspaces still
separate points. By compactness they give a proper representation
of $Y$ in a product of Euclidean spaces. Restrict to $X$.

(2) By Lemma~\ref{l:t-products} countably many coordinates suffice
to embed $X$. After normalizing these maps $\a_n$ to take values
in the unit balls, $x\mapsto(2^{-n}\a_n(x))_n$ gives the required
embedding into the weak unit ball of their Hilbert sum.
\end{proof}

A compact equicontinuous $G$-system is Euclidean-approximable:
its enveloping semigroup is a compact group acting continuously
(Theorem~\ref{t:E}(1)), so Theorem~\ref{t:Eucl} applies. Conversely,
products and subsystems of equicontinuous systems are equicontinuous.
Thus the compact AP systems are exactly the Euclidean-approximable ones.

For a Euclidean-approximable $G$-space $X$, take the closure of its
diagonal image in the product of the finite-dimensional balls.
This gives a proper $G$-compactification. The coordinate representations
give a homomorphism $j$ from $G$ into the product of the orthogonal
groups of the coordinate spaces. Its image $j(G)$, with the subspace
topology, is precompact.

\begin{prop} \label{q:precGr}
Let $G$ be a precompact group. A Tychonoff $G$-space $X$ is
$G$-Tychonoff iff it is Euclidean-approximable.
\end{prop}
\begin{proof}
Suppose $X$ admits a proper $G$-compactification $Y$. The action
induces a continuous homomorphism into $\Homeo(Y)$ with the compact-open
topology. This group is Raikov complete, so the action extends to the
compact completion of $G$. Apply Theorem~\ref{t:Eucl}(1) to $Y$ and
restrict to $X$. The converse follows from the preceding construction.
\end{proof}

Thus Question~\ref{q:locPrecvgr}(2) asks whether every Tychonoff
$G$-space is Euclidean-approximable for precompact $G$
\cite[Question~2.3]{Me-opit07}. By Remark~\ref{r:LocPrecompExt}
the answer is affirmative for Lindel\"of Tychonoff $X$, in particular
for separable metrizable $X$. For metrizable $G$,
Theorem~\ref{t:LocPrecompMetr} covers every metrizable $X$.
Even for a dense cyclic subgroup of the circle the question concerns
arbitrary Tychonoff $X$.

\begin{question}\label{q:Hchar}\openquestionindex{q:Hchar}{(2) Hilbert representable semigroups, (3) factors (answered in Theorem~\ref{t:Hilb-cascade-factor})} \
	\ben
	\item
	Is there a characterization of Hilbert representability of compact
	metrizable $G$-spaces $X$ in terms of the topological semigroup $E(X)$ alone?
	\item
	Characterize compact semitopological semigroups which can be embedded into the semigroup $\Theta(H)_w$ for some Hilbert space $H$.
	\item Is the class of Hilbert representable compact metric $G$-spaces closed
	under factors? See \cite[Question~7.6]{Me-opit07},
	\cite[Question~3.20]{Me-Hilb08}, \cite[Question~5.12(3)]{GM-survey14}
	and \cite[Problem~8.1]{GW-hilb}.
	\een
\end{question}

The answer to (1) is negative even if we are given the Ellis
compactification $G\to E(X)$. Indeed, in the
\hyperref[ex:common-Ellis]{example on p.~\pageref*{ex:common-Ellis}}
the two compact metrizable systems give the same dense inclusion
$G=\bigoplus_{n\in\N}\Z/2\Z\hookrightarrow 2^\N$. The translation
action on $2^\N$ is Hilbert representable by Theorem~\ref{t:Eucl}(2)
applied to the compact group $2^\N$ and restriction to $G$.
The action on the two convergent sequences is not even WAP, hence
is not reflexively representable (Theorem~\ref{t:mywap}).
For arbitrary compact spaces even the trivial action illustrates
the obstruction (see the discussion after \cite[Definition~2.6]{Me-Hilb08}).

For (2) see Exercise~\ref{ex:Hilbert-kernels} for a functional
criterion. A structural characterization would be of interest.
Ben Yaacov, Ibarluc\'ia and Tsankov \cite[Theorem~4.10]{BYIT18}
show that a semitopological $*$-semigroup compactification of a
pro-oligomorphic group is Hilbert representable iff it is an inverse
semigroup, equivalently iff its idempotents commute. For (3), every
$G$-factor of the Hilbert compactification of a pro-oligomorphic group
$G$ is Hilbert representable \cite[Theorem~4.8]{BYIT18}.
In general the answer to (3) is negative even for $G=\Z$,
by Theorem~\ref{t:Hilb-cascade-factor} below.

\sk
\subsection*{Hilbert functions, Eberlein groups and Roelcke precompact groups}

\label{s:Fourier}
\sk

\begin{defin} \label{d:Fourier}
Denote by $B(G)=B_{\R}(G)$ the set of all matrix coefficients\index[t]{matrix coefficient}
	\[
	m_{u,v}(g)=\langle h(g)u,v\rangle,\qquad g\in G,
	\]
	of strongly continuous orthogonal representations $h\colon G\to O(H)$
	on real Hilbert spaces, with $u,v\in H$. Finite direct sums and tensor
	products show that $B(G)$ is a subalgebra of $C(G)$.
	The complex version $B_{\C}(G)$ uses unitary representations on
complex Hilbert spaces and is the \emph{Fourier--Stieltjes algebra}\index[t]{Fourier--Stieltjes algebra}
	of Eymard \cite{Ey} for locally compact $G$.
	Complexification and realification give
	$B_{\C}(G)=B_{\R}(G)+iB_{\R}(G)$ \cite[Lemma~1.11]{Me-Hilb08}.
\end{defin}

For locally compact $G$, the algebra $B(G)$ is uniformly closed iff $G$
is finite \cite[Theorem~D]{Gardner72}, using the real--complex
identification above. Every continuous positive definite function is a
diagonal Hilbert coefficient. By polarization the continuous complex
positive definite functions span $B_{\C}(G)$ over $\C$.
In the real case diagonal coefficients satisfy $p(g^{-1})=p(g)$, whereas
the circle rotation representation has the odd coefficient $t\mapsto\sin t$.
Every Hilbert coefficient is wap, so $B(G)\subseteq\WAP(G)$.
The question whether $B(G)$ is dense in $\WAP(G)$
was raised by Eberlein, \cite{R}. This was the motivation for the
definition of Eberlein groups, a notion which was
originally applied to locally compact groups, see Chou \cite{Chou82} and Mayer \cite{Ma}.

\begin{defin} \label{d:Eberlein}
A topological group $G$ is called an \emph{Eberlein group}\index{Eberlein group}\index{topological group!Eberlein}\index[t]{Eberlein group}
if $\overline{B(G)}=\WAP(G)$, or, more explicitly, if every wap
function on $G$ is a uniform limit of Fourier--Stieltjes functions.
\end{defin}

The groups $\Z$ and $\R$ are not Eberlein \cite{R}.
More generally, Chou \cite{Chou82} proved that every locally
compact noncompact nilpotent group is not Eberlein.
Some examples of Eberlein groups are $U(H)$, $\SL_n(\R)$, $H_+[0,1]$,
$\Aut(\mu)$, $S(\N)$.
See below Examples \ref{r:inclusions}.

\begin{defin} \label{d:coming3}
Denote by $\Hilb(X)$\index[t]{Hilbert function} the set of all continuous functions on a
	$G$-space $X$ which come from Hilbert representable
	$G$-compactifications $\nu\colon X\to Y$ (Definitions~\ref{d:repr} and
	\ref{d:coming1}(1),(4)). In particular, for the
	canonical left $G$-space $X:=G$ we get the definition of
	$\Hilb(G)$.
\end{defin}

\begin{prop} \label{p:eq} \
	\ben
	\item $\Hilb(X)=\Hilb_{app}(X)$ for every (not necessarily compact)
	$G$-space $X$. In
	particular, $\Hilb(G)=\Hilb_{app}(G)$ for every topological group
	$G$.
	\item
	$\Hilb(X)$ is a closed $G$-subalgebra of $C(X)$.
	\item
	$\Hilb(G)$ is a  closed $G$-subalgebra of $\RUC(G)$.
	\item If $X$ is compact then it is Hilbert approximable iff
	$\Hilb(X)=C(X)$.
	\een
\end{prop}
\begin{proof}
	Apply Proposition~\ref{p:FunR=Appr} to Hilbert spaces. See also
	\cite[Proposition~3.5]{Me-Hilb08}.
\end{proof}

By Remark~\ref{r:univ}, the spectrum $X^{\Hilb}$ of $\Hilb(X)$
is the universal Hilbert approximable $G$-compactification of $X$,
a factor when $X$ is compact. For $X=G$ we obtain $G^{\Hilb}$.
In the reflexive case we get $X^{\WAP}$ by Theorem~\ref{t:mywap}
\cite{Me-FRepres03}, in particular the universal semitopological
semigroup compactification $G\to G^{\WAP}$ \cite{LG1}.

\begin{remark} \label{r:UnitaryGr}
	Let $G=U(H)$ with the strong operator topology on a complex Hilbert
	space $H$. Then $\Hilb(G)=\WAP(G)=\UC(G)$
	\cite[Remark~3.6(2)]{Me-Hilb08}. For infinite-dimensional $H$,
	Uspenskij \cite{Us-un} identifies the Roelcke completion with
	$\Theta(H)_w$. The real and imaginary parts of the matrix entries
	separate points there and are real Hilbert coefficients on $G$.
	Stone--Weierstrass gives uniform approximation of $\UC(G)$ by such
	coefficients. For finite-dimensional $H$, the completion is the
	compact group $U(H)$ itself, and Peter--Weyl gives the same algebra equality.
\end{remark}

\begin{prop} \label{p:AP}
	For every topological group $G$ and a
	$G$-space $X$ we have
	$$\AP(X) \subset \Hilb(X) \subset \WAP(X)$$
	$$\AP(G) \subset \Hilb(G) \subset \WAP(G) \subset \UC(G).$$
\end{prop}

For the first inclusion, an AP function comes from a compact equicontinuous
system, so Theorem~\ref{t:Eucl} and Proposition~\ref{p:eq} apply.
The next inclusion follows from reflexivity of Hilbert spaces.
See \cite[Proposition~3.7(2)]{Me-Hilb08}.

\begin{defin} \label{d:sEberlein} \
	\begin{enumerate}
		\item
		Let us say that a topological group $G$ is
\emph{strongly Eberlein}\index{strongly Eberlein group}\index{topological group!strongly Eberlein}\index[t]{strongly Eberlein group} (SE) if $\Hilb(G)=\UC(G)$.
		\footnote{In \cite[Definition~3.17]{Me-Hilb08} the term was used
		for the hypothesis of Theorem~\ref{t:Eberleingroup} below.}
		Equivalently, every $f\in\UC(G)$ is a uniform limit of real
		Hilbert matrix coefficients (Theorem~\ref{t:closure}).
		\item
We say that $G$ is a \emph{wap group}\index{wap group}\index[t]{wap group} if $\WAP(G)=\UC(G)$.
	\end{enumerate}
\end{defin}

A topological group is strongly Eberlein iff it is both a wap group
and Eberlein.

\sk

\begin{exam} \label{e:1point}
Let $G$ be locally compact and let $\lambda_G$ be its left regular
representation on $H=L_2(G,\mu_G;\C)$ for a left Haar measure $\mu_G$.
Its coefficients belong to the Fourier algebra $A(G)$, which vanishes
at infinity and is uniformly dense in $C_0(G,\C)$
\cite[Proposition~3.7]{Ey}. Hence the coefficients induce the topology
of $G$. For noncompact $G$, $\lambda_G(g)\to0$ in the weak operator
topology as $g\to\infty$, so the weak operator closure is the one-point
compactification $G_\infty$, with $\infty$ a zero. The real regular
representation gives the same compactification. For compact $G$ the
image is already compact.

\end{exam}

We record the consequences of this example.

\begin{lem} \label{l:C_0}
	For every locally compact group $G$ we have:
	\ben
	\item If $G$ is noncompact, the compact semitopological semigroup $G_\infty$ is Hilbert representable.
	\item $G$ is embedded into $\Is(H)$ for some Hilbert space $H$.
	\item $C_0(G)\subseteq\Hilb(G)$.
	\een
\end{lem}

\begin{proof}
Example~\ref{e:1point} gives (1) and (2), since on $\Is(H)$ the weak
and strong operator topologies agree. For (3) use the uniform density
of the real regular coefficients and Theorem~\ref{t:closure} below.
\end{proof}

\sk

For every reflexive representation $h\colon G \to \Is(V)$ the weak
closure of $h(G)$ in $\Theta(V)$ is a semitopological compact
semigroup which in fact is the enveloping semigroup of the action
$(G,B_V)$ of $G$ on the weakly compact unit ball $(B_V,w)$.
Indeed, pointwise weak convergence on $B_V$ is weak operator convergence.

\begin{lem} \label{l:BJM}
	Let $S$ be a semitopological semigroup and $h\colon S \to \Theta(V)$ be
	a weakly continuous representation on a reflexive Banach space
	$V$. Denote by $S_h$ the compact semitopological semigroup defined
as the weak operator closure of $h(S)$ in $\Theta(V)$. Then
$f\mapsto f\circ h$ is an isometric isomorphism of $C(S_h)$ onto
the closed unital coefficient algebra $A_h$.

\end{lem}
\begin{proof}
Density gives the isometry. The matrix entries separate points of
$S_h$, so Stone--Weierstrass gives the assertion as in
Lemma~\ref{l:by-coef-alg}. See also \cite[Lemma~4.8]{LG1} and \cite[VI.2.12]{BJM}.
\end{proof}

\begin{thm}\label{t:closure} \cite[Theorem~3.12]{Me-Hilb08}
For every topological group $G$, $\Hilb(G)=\overline{B(G)}$,
the uniform closure of $B(G)$ in $C(G)$ (the Eberlein algebra).
\end{thm}
\begin{proof}
	Let $f(g)=\langle\pi(g)u,v\rangle$ for a strongly continuous orthogonal
	representation $\pi$ on $H$. The weak orbit closure
	$Y=\overline{\pi(G)u}^{\,w}$ is compact. The action on $Y$ is jointly
	continuous, since $Y$ is bounded and $g\mapsto\pi(g)^*v'$ is norm
	continuous for every $v'\in H$. After rescaling the ball if necessary,
	$Y$ is Hilbert representable by the adjoint co-representation.
	The map $g\mapsto\pi(g)u$ has dense image in $Y$, and
	$y\mapsto\langle y,v\rangle$ pulls back to $f$. Hence $B(G)\subseteq
\Hilb(G)$, and Proposition~\ref{p:eq}(2) gives $\overline{B(G)}\subseteq\Hilb(G)$.

	Conversely, let $f(g)=F(gx_0)$, where $F\in C(X)$ and $X$ is a Hilbert
	representable compact $G$-flow with dense orbit $Gx_0$. Choose an
	equivariant embedding $\a\colon X\to(B_H,w)$ for an orthogonal
representation $\pi$ (Remark~\ref{r:mat}). The functions
$x\mapsto\langle\a(x),v\rangle$, $v\in H$, separate points of $X$.
By Stone--Weierstrass, $F$ is a uniform limit of polynomials in
these functions. Along $Gx_0$ each coordinate is a matrix coefficient
of $\pi$. Since $B(G)$ is a unital algebra, $f\in\overline{B(G)}$.
\end{proof}

We obtain the following consequence of Theorem~\ref{t:closure}
and Remark~\ref{r:univ}.

\begin{cor} \label{UnivHilbRepr}
	Let $G$ be a topological group.
The compactification $G\to G^{\Hilb}$ is universal among Hilbert
representable semigroup compactifications of $G$.
\end{cor}
\begin{proof}
	Choose one orthogonal representation realizing each $f\in B(G)$ and
	let $\pi$ be their Hilbert direct sum. Then $A_\pi=cl(B(G))=\Hilb(G)$
	by Theorem~\ref{t:closure}. By Lemma~\ref{l:BJM}, the weak operator
	closure of $\pi(G)$ realizes $G^{\Hilb}$. For any Hilbert representable
	semigroup compactification, compose its dense homomorphism with its
	operator embedding to obtain $h$. On the range of the contractive
	projection $h(e)$, the operators $h(g)$ are orthogonal and weak
	operator continuity implies strong continuity. Compression retains
	all operators since $h(g)=h(e)h(g)h(e)$. Thus $A_h\subseteq\Hilb(G)$,
	and the compactification is a semigroup factor of $G^{\Hilb}$.
\end{proof}

For locally compact groups see also Spronk and Stokke \cite[Theorem~3.14]{SpronkStokke13}.

\begin{cor} \label{c:Eberlein} Let $G$  be a topological group.
	Then $G$ is Eberlein if and only if $\Hilb(G)=\WAP(G)$.
\end{cor}

For a semitopological monoid $S$, take the coefficients of unital weak
operator continuous homomorphisms $h\colon S\to\Theta(H)$. Direct sums
and tensor products make these coefficients a unital algebra. Its uniform
closure consists of the functions coming from weakly Hilbert representable
compact $S$-spaces with separately continuous actions and a distinguished
point with dense orbit. Indeed the weak orbit construction and evaluation at the
image of the identity in the proof of Theorem~\ref{t:closure} work with
weak operator continuity. Countably many such representations combine in
a Hilbert direct sum, giving closedness as in Proposition~\ref{p:eq}.
The direct sum argument of Corollary~\ref{UnivHilbRepr} gives the
corresponding universal Hilbert representable semigroup compactification.

\sk

The Bohr compactification $G\to bG=G^{AP}$ is proper iff $G$ is
precompact. A topological group $G$ is Hilbert representable iff $B(G)$
induces its topology, equivalently iff continuous real positive definite
functions separate the identity from closed sets missing it. Indeed,
for an orthogonal representation $\pi$,
$\|\pi(g)v-v\|^2=2(\|v\|^2-\langle\pi(g)v,v\rangle)$.
Sublevel sets of finite sums of these squared displacements form a
neighborhood base at the identity for the induced topology.

\sk

Now we can prove the following result which distinguishes the
reflexive and Hilbert representability of $G$-flows for many
natural groups.

\begin{thm} \label{t:Eberleingroup}
	\cite[Theorem~3.14]{Me-Hilb08} Let $G$ be a separable
	topological group such that every reflexively representable metric
	compact point-transitive $G$-flow is Hilbert representable.
	Then $G$ is an Eberlein group.
\end{thm}
\begin{proof}
Let $f\in\WAP(G)$. Since $f\in\RUC(G)$ and $G$ is separable,
$fG$ is norm separable. The closed unital algebra generated by $fG$ is therefore separable.
Thus the cyclic system $G_f$ is compact
metrizable, point-transitive and WAP (Lemma~\ref{l:classes}(1)).
By Theorem~\ref{t:mywap}(3) it is reflexively representable, hence
Hilbert representable by hypothesis. Thus $f\in\Hilb(G)$.
Apply Proposition~\ref{p:AP} and Corollary~\ref{c:Eberlein}.
\end{proof}

The following result answers a question of T. Downarowicz at the
2005 Dynamical Systems Conference in Prague \cite[Theorem~3.15]{Me-Hilb08}.

\begin{thm} \label{t:mainDown} \
	\ben
	\item
	There exists a self-homeomorphism $\sigma\colon X\to X$ of a compact
	metric space with a dense $\Z$-orbit such that the invertible cascade
	$(\Z,X)$ is reflexively but not Hilbert representable.
	\item
	There exists a compact metric point-transitive $\R$-flow which is
	reflexively but not Hilbert representable.
	\een
\end{thm}
\begin{proof}
	By a classical result of Rudin \cite{R}
	there exist WAP functions on $\Z$ and $\R$ which cannot be uniformly approximated by Fourier-Stieltjes transforms
	(see also the \hyperref[s:Gl-Weiss]{recurrent examples on $\Z$} below).
	Hence,
	the groups $\Z$ and $\R$ are not
	Eberlein groups.
	Therefore, we can apply Theorem \ref{t:Eberleingroup}.
\end{proof}

\sk
{\bf Semitopological semigroups and their representations}

\sk

\begin{remark} \label{weight}
	For every noncompact locally compact group $G$, the semigroup
	$G_\infty$ embeds into $\Theta_w(H)$ for a Hilbert space $H$
	(Lemma~\ref{l:C_0}(1)). Every compact semitopological semigroup $S$
	embeds into $\Theta_w(V)$ for a reflexive space $V$
	(Theorem~\ref{f:sem-in-ref}). If $S$ is metrizable, $V$ can be chosen
	separable \cite[Remark~3.2]{Me-OperTop01}. Theorem~\ref{t:semit}
	below gives a compact metrizable example admitting no Hilbert representation.
\end{remark}

\begin{lem} \label{l:Hilbsem}
	Let $S$ be a compact semitopological monoid. The following are equivalent.
	\ben
	\item $S$ admits a topological semigroup embedding into $\Theta_w(H)$
	for some Hilbert space $H$.
	\item The left regular action $(S,S)$ is weakly Hilbert approximable.
	\een
	If $S$ is metrizable, these conditions are also equivalent to weak
	Hilbert representability of the left regular action.
\end{lem}
\begin{proof}
	$(1)\Rightarrow(2)$. Let $h\colon S\hookrightarrow\Theta_w(H)$ be
	an embedding. The contractive idempotent $P=h(e)$ is an orthogonal
	projection. Since $h(t)=Ph(t)P$, restriction to $PH$ gives a unital
	embedding. For every $v\in B_{PH}$ the map
	$\a_v(t)=h(t)v$ is weakly continuous and $S$-equivariant for the
	natural action. These maps separate points, and $s\mapsto h(s)^*$
	is a weak operator continuous co-representation.

	$(2)\Rightarrow(1)$. By Remark~\ref{r:mat} there are weak operator
	continuous homomorphisms $h_i\colon S\to\Theta(H_i)$ and a separating
	family of weakly continuous equivariant maps $\a_i\colon S\to B_{H_i}$.
	Since $\a_i(s)=h_i(s)\a_i(e)$, the operators $h_i$ separate points of $S$.
	The direct sum $h=\bigoplus_i h_i$ is weak operator continuous:
	each matrix entry is a uniform limit of finite sums of matrix entries,
	by Cauchy--Schwarz and contractivity. Compactness of $S$ now makes $h$
	a topological embedding.

	If $S$ is metrizable, $S^2\setminus\Delta$ is second countable.
	The open sets where $\a_i(s)\ne\a_i(t)$ have a countable subcover.
	Writing the selected maps as $\a_n$ ($n\ge 1$), the map
	$s\mapsto(2^{-n}\a_n(s))_n$ is a weakly continuous equivariant
	embedding into the unit ball of their Hilbert direct sum.
\end{proof}

The identity assumption in this formulation of \cite[Lemma~4.5]{Me-Hilb08}
is essential. On the discrete two-element semigroup with $st=t$ the left
action is trivial, hence Hilbert representable. In any representation by
Hilbert space contractions the two idempotents have orthogonal projections
$P,Q$ as images. The relations $PQ=Q$ and $QP=P$ give $P=Q$ on taking
adjoints, so there is no embedding.

Weak operator continuity in (2) also matters. For the bilateral shift
$U$ on $\ell_2(\Z)$, both $U^n$ and $U^{-n}$ converge weakly to zero
as operators, while $U^nU^{-n}=I$. Thus multiplication on
$\Theta_w(\ell_2(\Z))$ is not jointly continuous. Its left regular
action is weakly Hilbert approximable by the lemma. Strongly continuous
co-representations would give jointly continuous dual actions on the
weak unit balls, and hence a jointly continuous action on their subsystem.

\begin{fact} \label{f:waptrans}
	\emph{(See \cite[Fact~4.6]{Me-Hilb08}, cf.\ \cite[Fact~2]{Dow}
	and \cite[Theorem~1.48]{Gl-book}.)}
	Let $X$ be a compact point-transitive wap $G$-flow. If $G$ is commutative then
	the enveloping semigroup $E(X)$ is commutative and the flows $(G,
	E(X))$ and $(G,X)$ are topologically isomorphic.
\end{fact}
\begin{proof}
	Since $X$ is wap, $E(X)$ is semitopological. Its dense image of $G$
	is commutative, hence so is $E(X)$ by separate continuity. Evaluation
	at a transitive point $x_0$ maps $E(X)$ continuously onto $X$. If
	$p x_0=q x_0$, then $p$ and $q$ agree on $Gx_0$ by commutativity,
	and on $X$ by continuity. Thus evaluation is an isomorphism of $G$-flows.
\end{proof}

\begin{thm} \label{t:semit}
	There exists a compact metrizable semitopological monoid $S$ with a
	dense cyclic subgroup (hence monothetic and commutative) which is
	reflexively but not Hilbert representable.
\end{thm}
\begin{proof}
Take the cascade $X$ of Theorem~\ref{t:mainDown}(1).
It is WAP, so evaluation at a transitive point identifies $S=E(X)$
with $X$ as a $\Z$-flow by Fact~\ref{f:waptrans}. Thus $S$ is
metrizable, with the image of $\Z$ as a dense cyclic subgroup.
It is reflexively representable by Theorem~\ref{f:sem-in-ref}.
A Hilbert embedding of $S$ would give a weak Hilbert representation
of its left regular action by Lemma~\ref{l:Hilbsem}. Restriction to
the discrete group $\Z$ gives a Hilbert representation of $X$,
a contradiction.
\end{proof}

\begin{cor} \label{c:strangeoperator}
	There exists a separable reflexive Banach space $V$ and a linear
	isometry $u \in \Is(V) \subset \Theta(V)$ such that the
	corresponding monothetic metrizable semitopological semigroup
	$S_u:=cl_w(\{u^k\}_{k \in \Z}) \subset \Theta(V)$ is not Hilbert
	representable. That is, $S_u$ is not topologically isomorphic to a
	subsemigroup of $\Theta (H)$ for any Hilbert space $H$.
\end{cor}
\begin{proof}
	By Remark~\ref{weight}, the monoid $S$ of Theorem~\ref{t:semit}
	embeds by $h$ into $\Theta_w(V)$ for a separable reflexive $V$.
	Restrict to the closed range of the contractive projection $P=h(e)$.
	Since $h(s)=Ph(s)P$, this restriction preserves the embedding and
	makes it unital. The generator of the dense cyclic subgroup and its
	inverse give inverse contractions, so its image $u$ is a surjective
	isometry. By compactness the image of $S$ is precisely the weak
	operator closure of $\{u^k:k\in\Z\}$.
\end{proof}

\sk

\sk
\subsection*{Recurrent examples of Glasner and Weiss}
\label{s:Gl-Weiss}

For the shift $Sf(j)=f(j+1)$ on $\ell_\infty(\Z)$, call $f$
\emph{recurrent} if $\|S^{n_k}f-f\|_\infty\to0$ for some $n_k\to+\infty$.
Glasner and Weiss \cite[Corollaries~5.2 and~6.3]{GW-hilb} obtained
recurrent functions in each of $\WAP(\Z)\setminus\Hilb(\Z)$ and
$\Hilb(\Z)\setminus B(\Z)$. The first example strengthens Rudin's
result. Their complex-valued formulation gives the real one here:
recurrence passes to both real and imaginary parts, and at least one
part must lie outside the smaller algebra.

Their characterization and structure theorem are \cite[Proposition~2.6 and Theorem~3.1]{GW-hilb}.

\begin{thm} [Glasner-Weiss]\label{t:GW1}
	Let $(X,x_0,T)$ be a pointed compact $\Z$-system with dense orbit of
	$x_0$. It is Hilbert representable iff it is isomorphic as a pointed
	system to the shift orbit closure of a real positive definite function
	$f\in\ell_\infty(\Z)$, with distinguished point $f$ and the topology
	of pointwise convergence in $\R^\Z$.
\end{thm}
\begin{proof}
	In a real Hilbert representation let $v$ represent $x_0$ and $U$
	represent $T$. In the closed linear span of $\{U^nv:n\in\Z\}$,
	the map $y\mapsto(\langle U^jy,v\rangle)_{j\in\Z}$ is weakly
	continuous and injective. It takes $v$ to the positive definite
	function $f(j)=\langle U^jv,v\rangle$ and intertwines $U$ with
	the shift. Compactness gives the claimed orbit closure.
	Conversely, apply this construction to the cyclic orthogonal
	representation of a real positive definite $f$.
\end{proof}

In the terminology of \cite[Definition~2.2(5)]{GW-hilb}, a pointed
system $(Y,y_0,T)$ with dense orbit is a \emph{Hilbert system}\index[t]{Hilbert system} if
$(F(T^ny_0))_{n\in\Z}\in\Hilb(\Z)$ for every $F\in C(Y)$.
Here \emph{recurrent-transitive} means point-transitive with no isolated points.

\begin{thm}[Glasner-Weiss]\label{t:GW2}
	Every metrizable recurrent-transitive Hilbert system $(Y,T)$
	admits
	a commutative diagram
	\begin{equation*}
		\xymatrix
		{
			(X,U) \ar[dd]_{\pi}\ar[dr]^{\sigma}  & \\
			& (\tilde{Y},\tilde{T})\ar[dl]^{\rho}\\
			(Y,T) &
		}
	\end{equation*}
	with $(X,U)$ recurrent-transitive and Hilbert representable.
	The map $\sigma$ is the quotient by a compact group of automorphisms
	commuting with $U$, and $\rho$ is an almost one-to-one extension.
\end{thm}

\nt\textbf{Factors of Hilbert systems.}\enspace
Which of the two extensions in Theorem~\ref{t:GW2} can be omitted?
This is Problem~8.1 of Glasner and Weiss \cite{GW-hilb}
(see also \cite[Question~6.15]{GM-survey14}).
Recall that a factor map is \emph{almost one-to-one}\index[t]{almost one-to-one factor}
if the union of its singleton fibers is a dense $G_\delta$ in the domain.
We first show that $(\tilde Y,\tilde T)$ is Hilbert representable.

\begin{prop}\label{p:Hilb-compact-factor} \AIproofmark[OpenAI Codex]
Let $X$ be a Hilbert representable compact $G$-space. Then $P(X)$
admits an affine $G$-embedding into the weak unit ball of a Hilbert
space with an orthogonal $G$-action. In particular, if a compact
group $K$ acts continuously on $X$ by $G$-automorphisms, then the
\emph{compact group-factor}\index[t]{compact group-factor} $X/K$
is Hilbert representable.
\end{prop}
\begin{proof}
Choose a $G$-embedding $\a\colon X\to(B_H,w)$ for an orthogonal
representation on a real Hilbert space $H$. Put
\[
 \Phi(\mu)=\left(2^{-n}\int_X \a(x)^{\otimes n}\,d\mu(x)\right)_{n\ge1}
 \ \in\ \bigoplus_{n\ge1}H^{\otimes n}.
\]
Take the integrals weakly. Clearly $\|\Phi(\mu)\|\le1$ and $\Phi$
is affine and equivariant for the direct sum of the tensor powers.
Testing the $n$-th coordinate on elementary tensors gives, up to
$2^{-n}$, the integrals of products of $n$ functions of the form
$x\mapsto\langle\a(x),v\rangle$, $v\in H$. Hence $\Phi$ is weakly
continuous by density and the uniform bound, and injective by
Stone--Weierstrass.

For normalized Haar measure $\lambda$ on $K$, the map
$Kx\mapsto\int_K\delta_{kx}\,d\lambda(k)$ is a continuous $G$-map into $P(X)$. It is injective since the measure has support $Kx$.
\end{proof}

T.~Ibarluc\'ia used a related tensor argument for the randomization of
semitopological semigroups \cite[Theorem~4.9]{IbarRandom17}.

The situation changes for almost one-to-one factors. In
\cite{MacIverHilbert26} D.R.~MacIver, with OpenAI Codex, gave a
negative answer to Question~\ref{q:Hchar}(3) for the orthogonal group with the discrete topology by collapsing a smaller ball in the weak unit ball.
We adapt this idea to the powers of a single unitary operator.

\begin{thm}\label{t:Hilb-cascade-factor} \AIproofmark[OpenAI Codex]
There exists an almost one-to-one factor map
$\pi\colon(X,U)\to(Y,T)$ between metrizable recurrent-transitive
cascades with just one nonsingleton fiber. Both cascades are uniformly
rigid.\index[t]{uniformly rigid cascade} The system $X$ is Hilbert representable, while $Y$ is a
nontrivial Hilbert system with no nontrivial Hilbert representable
factor. For a transitive point $y_0$ of $Y$,
\[
 \{(F(T^ny_0))_{n\in\Z}:F\in C(Y,\C)\}\cap B_{\C}(\Z)=\C\ch .
\]
\end{thm}
\begin{proof}
Let $\eps_j$, $j\ge1$, be independent symmetric signs on their
product probability space. On the complex $L_2$-space let $U$ be multiplication by
$\exp(2\pi i\sum_{j\ge1}\eps_j/q_j)$, where $q_j=2^{j^2}$.
Since $q_j$ divides $q_{j+1}$ and $q_j\sum_{l>j}1/q_l\to0$,
we have $\|U^{q_j}-I\|\to0$. For fixed $k\ge3$ we claim that
\[
 U^{\pm q_j/2^k}\longrightarrow r_k I
 \quad\text{in the weak operator topology},\qquad
 r_k=\cos(2\pi/2^k)\uparrow1 .
\]
Indeed, $q_j/(2^k q_l)$ is an integer for $l<j$ and $j$ large,
and the tail tends uniformly to zero. The remaining multiplier
$\exp(\pm2\pi i\eps_j/2^k)$ has mean $r_k$ and is independent of
any fixed finite set of coordinates for large $j$. Now use the
density of functions depending on finitely many coordinates.

Put $X=\overline{\{U^n\ch:n\in\Z\}}^{\,w}$ and collapse
$C=\{x\in X:\|x\|\le1/2\}$ to a point $o$. As $C$ is closed and invariant,
$Y=X/C$ is a compact metrizable factor. The weak limits give
$r_kX\subset X$, so $C$ contains $r_k^m\ch$ for large $m$ and also $0$.
The orbit of $\ch$ is infinite since its weak closure contains
the distinct points $r_k\ch$. Every point of this dense orbit has
norm one and hence a singleton fiber. The $q_j$-th powers converge uniformly to the identity on both
systems. Hence the points of both infinite dense orbits are recurrent
and neither system has isolated points. Viewing $L_2$ as a real Hilbert space gives a Hilbert representation
of $X$. Pulling functions back to $X$ shows that $Y$ is a Hilbert system.

On $Y$ the positive and negative powers above have the same
pointwise limit $p_k([x])=[r_kx]$. Thus $p_k\to\mathrm{id}_Y$ pointwise,
whereas some power of each $p_k$ is constant, equal to $o$.
Let $\beta$ be a weakly continuous equivariant map of $Y$ into
a Hilbert space with an orthogonal or unitary action. Subtracting
the fixed vector $\beta(o)$, assume $\beta(o)=0$. For $p=p_k$ and $n_j=q_j/2^k$ we have
\[
 \|\beta(py)\|^2
 =\lim_j\langle\beta(T^{n_j}y),\beta(py)\rangle
 =\lim_j\langle\beta(y),\beta(T^{-n_j}py)\rangle
 =\langle\beta(y),\beta(p^2y)\rangle .
\]
If $\beta p^m=0$ for $m\ge2$, replacing $y$ by $p^{m-2}y$ gives
$\beta p^{m-1}=0$. Thus $\beta p_k=0$ for every $k$.
Letting $k\to\infty$ gives $\beta=0$.

Finally, suppose $F(T^ny_0)=\langle V^nu,v\rangle$ for a unitary
operator $V$. Projecting $u$ onto the cyclic subspace of $v$, we
may assume that the $V^mv$, $m\in\Z$, span a dense subspace.
Then $T^ny_0\mapsto V^nu$ extends to a weakly continuous equivariant
map on $Y$. Indeed, in the closure of its graph in $Y$ times a weakly
compact ball, the vector over $y$ is uniquely determined by its
inner products $F(T^{-m}y)$ with $V^mv$. Hence this map is constant,
and so is $F$.
\end{proof}

For the divisibility construction compare T.~Eisner and S.~Grivaux
\cite[Proposition~3.8]{EisnerGrivaux11}. For scalar weak limits see
A.M.~Stepin \cite{Stepin87} and T.~Eisner and V.~Gillet
\cite[Theorem~3.4 and Corollary~3.5]{EisnerGillet26}.
An example of S.~Grivaux using a Kronecker set gives both properties
of $U$ \cite[Proposition~4.1 and Remark~4.2]{EisnerGillet26}.

\smallskip
\nt\textbf{Answers to Glasner and Weiss.}\enspace
Theorem~\ref{t:Hilb-cascade-factor} answers Problem~8.2 of
\cite{GW-hilb} affirmatively and Problem~8.1(a) negatively.
The same $Y$ cannot be a compact group-factor of a Hilbert
representable system by Proposition~\ref{p:Hilb-compact-factor},
so the answer to (b) is negative. On the other hand, applying this
proposition to $\sigma$ in Theorem~\ref{t:GW2}, we see that every
metrizable recurrent-transitive Hilbert system is an almost
one-to-one factor of a Hilbert representable system. This answers
(c) affirmatively.

\begin{defin} \label{d:Roelcke} A topological group $G$ is
\emph{Roelcke precompact}\index{Roelcke-precompact}\index{topological group!Roelcke-precompact}\index[t]{Roelcke precompact group} if the lower uniform
	structure $\mathcal{U}_{L \wedge R}$ is precompact. The corresponding compact completion
	is the {\em Roelcke compactification} of $G$.
\end{defin}

For every topological group the Samuel compactification of the Roelcke
uniformity is the spectrum of $\UC(G)=\LUC(G)\cap\RUC(G)$. In the
precompact case it coincides with the uniform completion in
Definition~\ref{d:Roelcke}. Roelcke precompactness means that for every
identity neighborhood $U$ there is a finite $F\subseteq G$ with $G=UFU$.
For locally compact $G$, taking $U$ relatively compact shows that $G$
is compact. Conversely every compact group is Roelcke precompact.
For abelian groups the left and right uniformities coincide, so Roelcke
precompactness is equivalent to precompactness. For more on these
groups see Uspenskij \cite{Usp-comp,U01,Usp-sub}.
Every topological group embeds into a Roelcke precompact group \cite[Theorem~1.3]{Usp-sub}.
Polish examples include $\Is(\U_1)$ with the pointwise topology,
$U(H)$ for separable $H$ with the strong operator topology, and
$\Homeo(2^\omega)$ and $\Homeo_+[0,1]$ with the compact-open topology
\cite{Usp-comp,U01}. The full permutation group $S(X)$ of a countable
discrete set with the pointwise topology and $\Homeo[0,1]$ with the
compact-open topology are further examples \cite[p.~169]{RD}.
See also \cite[sections 12 and 13]{GM-NewAlg08} where a new proof is given for $S(\N)$ and $\Homeo(2^{\omega})$.
In \cite{Gl-R} Glasner shows that the Polish group $\Aut(\mu)$ is Roelcke precompact (see Example \ref{r:inclusions}(3) below).
\phantomsection\label{t:Tsankov}For a characterization of Roelcke precompact closed subgroups of $S(\N)$ see Tsankov \cite[Theorem~2.4]{Ts}.

\sk

Next we mention some examples of Eberlein and strong Eberlein
groups.

\begin{examples}\label{r:inclusions}
	\begin{enumerate}
		\item
		The Polish group $G=\Homeo_+[0,1]$ is Eberlein but not strongly
		Eberlein. Indeed, $\WAP(G)$ consists of the constants
		\cite[Main Theorem~3.1]{Me-Rup01}, so the same holds for
		$\Hilb(G)$, whereas $\UC(G)$ induces the topology of $G$.
		\item For $U(H)$ with the strong operator topology, see
		Remark~\ref{r:UnitaryGr}: $\Hilb(G)=\WAP(G)=\UC(G)$ for $G=U(H)$
		\cite[Remark~3.6(2)]{Me-Hilb08}.
		\item
		Let $(X,\mu)$ be an atomless standard Borel
		probability space.
		We denote by $\Aut(\mu)$ the Polish group of measure preserving
		automorphisms of $(X,\mu)$ equipped with the weak topology.
		For $G=\Aut(\mu)$ the Koopman map $T\mapsto U_T$ on $H=L_2(X,\mu)$
		is given by $U_T f=f\circ T^{-1}$. Glasner \cite[Theorem~1.1 and
		Corollary~1.2]{Gl-R} identifies the Roelcke compactification with
		the weak operator closure of the Koopman image, the compact space of
		Markov operators. These are the contractions $K$ with
		$K\ch=K^*\ch=\ch$ and $Kf\ge0$ for $f\ge0$. In particular $G$ is
		Roelcke precompact and $\Hilb(G)=\WAP(G)=\UC(G)$.
		\item
		The group $G=\Homeo(C)$ of the Cantor set acts oligomorphically on
		its countable Boolean algebra of clopen sets. It is Roelcke precompact
		and Eberlein \cite[Example~3.14(2)]{BYIT18}. More precisely,
		$\Hilb(G)=\WAP(G)=\SUC(G)\subsetneq\UC(G)$
		\cite[Theorem~2.9]{Ibar}, \cite[Theorem~13.4]{GM-NewAlg08}.
		Thus $G$ is not strongly Eberlein. For $\SUC(G)$ see
		Definition~\ref{d:SUC}.
		\item
		Every connected semisimple Lie group with finite center is Eberlein
		by Veech's theorem \cite[Theorem~1.2]{V}, see also \cite{Chou82}.
		For $G=\SL_n(\R)$, $n\ge2$, Corollary~\ref{c:SL_n} and
		Lemma~\ref{l:C_0} give $\Hilb(G)=\WAP(G)=C_0(G)+\R 1$.
		This inclusion in $\UC(G)$ is strict. Indeed,
		$f(g)=\cos(\log\|g\|)$, for the Euclidean operator norm, belongs
		to $\UC(G)$: left or right multiplication by $h$ changes
		$\log\|g\|$ by at most $\max(\log\|h\|,\log\|h^{-1}\|)$.
		Along $\operatorname{diag}(e^t,e^{-t},1,\ldots,1)$, $t\ge0$,
		we have $f(g)=\cos t$, so $f$ has no limit at infinity.
		\item $S(\N)$ with the pointwise topology is strongly Eberlein
		\cite[Theorem~6.12]{GM-survey14}.
	\end{enumerate}
\end{examples}

\sk
\section{Asplund Banach spaces and HNS-dynamical systems}
\label{s:HNS}

In this section the acting semigroup $S$ is a semitopological monoid with
identity $e$, and its actions are unital and separately continuous.
We specify joint continuity when it is needed.

For compact $X$ the two definitions of HNS
(Definitions~\ref{d:HNS+tame} and~\ref{d:HNS0}) agree.
Indeed, $C(X)$ generates the compatible uniformity on $X$.
By Lemma~\ref{l:FrFam}(1), the translations form a fragmented
family iff $fS$ is fragmented for each $f\in C(X)$.

By Theorem~\ref{t:Bomba}, compact HNS systems are precisely the weakly
Asplund approximable systems. In the metrizable case they are weakly
Asplund representable. For jointly continuous actions the
representations can be chosen strongly continuous.
In particular, every compact Asplund representable (RN) system is
nonsensitive for its unique compatible uniformity (Corollary~\ref{c:RNisHNS}).

We begin with a generalized version of the notion of dynamical sensitivity.

\begin{defin}  \label{d:HNS0} \cite[Definition~9.1]{GM-hns06}
	Let $(X,\tau)$ be an $S$-space endowed with a
	uniform structure $\mu$.
	\begin{enumerate}
		\item
$(S,X)$ has \emph{sensitive dependence on initial conditions}\index[t]{sensitive dependence on initial conditions}
		(or, simply is {\it sensitive}) if there exists an $\ep \in \mu$ such that for every open nonempty subset
		$O \subset X$ there exist $s \in S$ and $x,y \in O$ such that $(sx,sy) \notin \ep$.
		\item Otherwise we say that $(S,X)$ is {\em non-sensitive\/}, NS for short.
		This means that for every $\ep \in \mu$ there exists an
		open nonempty subset $O$ of $X$ such that $sO$ is $\ep$-small in
		$(X, \mu)$ for all $s \in S$.
		\item (nonsensitivity for subsets)
		 We say that a nonempty subset $A \subset X$ is \textit{nonsensitive} (NS) if for every $\eps \in \mu$ there exists an open subset $O$ of $X$ such that $O \cap A$ is nonempty and $s(O \cap A)$ is $\eps$-small for every $s \in S$.
\item We call $(S,X)$ \emph{hereditarily nonsensitive} (HNS)\index[t]{hereditary nonsensitivity (HNS)}
if every nonempty subset of $X$ is NS.
	\end{enumerate}
\end{defin}

\sk

This applies Definition~\ref{d:sens-new} to the translations
$x\mapsto sx$, $s\in S$. For group actions we have the following
criterion (cf.~\cite[Lemma~9.4]{GM-hns06}).

\begin{lem} \label{l:minimalNS}
	Let a semitopological group $G$ act separately continuously on $X$,
	and let $\mu$ be a uniformity on $X$. The following are equivalent.
	\begin{enumerate}
		\item $X$ is HNS;
		\item Every nonempty closed $G$-invariant subset $Y$ is NS.
	\end{enumerate}
\end{lem}
\begin{proof}
	(1) $\Rightarrow$ (2) is trivial.

	(2) $\Rightarrow$ (1). Let $A\subset X$ be nonempty and let $\eps\in\mu$.
	The closed $G$-invariant subset $Y:=cl(GA)$ is NS. Choose an open $O\subset X$
	meeting $Y$ such that $g(O\cap Y)$ is $\eps$-small for every $g\in G$.
	By density there exists $g_0\in G$ such that $O\cap g_0A\ne\emptyset$.
	Then $g_0^{-1}O$ is open and meets $A$. For every $g\in G$ we have
	$g(g_0^{-1}O\cap A)\subset gg_0^{-1}(O\cap Y)$, which gives the required smallness.
\end{proof}

In particular, for minimal $G$-systems nonsensitivity is equivalent
to hereditary nonsensitivity.
\begin{lem} \label{d:HNS} \cite[Definition~6.8]{GM-AffComp13}
	Let $X$ be a compact $S$-space with its unique compatible uniformity $\mu$. The following conditions are equivalent:

	\ben
	\item $X$ is HNS;
	\item
	The family of translations $\widetilde{S}:=\{\tilde{s}\colon X\to X\}_{s\in S}$ is fragmented in the sense of Definition~\ref{d:fr-family}(1).
	\item
	$E(S,X)$ %
	is a fragmented family of maps from $X$ into itself.
	\item The identity map $\id\colon(X,top(\mu))\to(X,\mu_S)$ is fragmented,
	where $\mu_S$ is generated by the entourages
	\[
	\epsilon_S=\{(x,x')\in X\times X:(sx,sx')\in\epsilon
		\text{ for every }s\in S\},\qquad \epsilon\in\mu.
	\]
	\een
\end{lem}
\begin{proof}
	The equivalence of (1), (2)  and (4) is evident from the definitions.
	Clearly, (3) implies (2). As to the implication (2) $\Rightarrow$ (3),
	observe that the pointwise closure of a fragmented family is again
	a fragmented family, Lemma \ref{l:fr-f-cls}. %
\end{proof}

For more details about (non)sensitivity of dynamical systems refer e.g. to \cite{AAB1, GW93,GM-hns06}.

\begin{lem} \label{l:HNS-prop} \cite[Lemma~6.9]{GM-AffComp13}
	\ben
	\item For every $S$
	the class of HNS compact $S$-systems is closed under subsystems,
	arbitrary products and factors.
	\item
	For every HNS compact $S$-system $X$
	the corresponding enveloping semigroup $E(X)$ is
	HNS both as an $S$-system and as a semigroup (in the sense of Definition \ref{d:sem2}).
	\item Let $P$ be an HNS-semigroup with identity (Definition~\ref{d:sem2}).
	If $j\colon S\to P$ is a continuous unital homomorphism with
	$j(S)\subseteq\Lambda(P)$, then $P$ is HNS for the action $sx=j(s)x$.
	\item The HNS-semigroups with identity are precisely the enveloping
	semigroups of compact HNS systems with an acting monoid, up to isomorphism.
	\een
\end{lem}
\begin{proof}
(1) For subsystems restrict the translation family. For products
use Lemma~\ref{l:FrFam}(4). If $\pi\colon X\to Y$ is a factor map,
the family $x\mapsto\pi(sx)$ is fragmented by uniform continuity of
$\pi$. Since $\pi(sx)=s\pi(x)$, apply Lemma~\ref{r:fr1}(1).
The argument also works for semigroups without identity.

	(2) Put $E=E(S,X)$ and let $j_X\colon S\to E$ be the Ellis compactification.
	By (1), the closed $S$-subsystem $E\subset X^X$ is HNS. Its translations
	$\lambda_{j_X(s)}$ form a fragmented family. By right topologicity the map
	$p\mapsto\lambda_p$ from $E$ to $E^E$ is continuous. Thus the pointwise
	closure of this family consists of all $\lambda_p$, $p\in E$, by density
	of $j_X(S)$ and compactness of $E$. Lemma~\ref{l:fr-f-cls} gives (2).

	(3) The translations $\lambda_{j(s)}$ form a subfamily of the
	fragmented left translations of $P$.

	(4) In (2), $j_X(e)=\id_X$ is the identity of $E$. Conversely, the
	topological center $\Lambda(P)$ is a dense submonoid of $P$. Apply (3)
	to its inclusion into $P$. The map $p\mapsto\lambda_p$ identifies $P$
	with $E(\Lambda(P),P)$, with inverse given by evaluation at the identity
	of $P$ (Lemma~\ref{l:Env-all}(4)).
\end{proof}

\begin{thm} \label{t:F-semig} \cite[Theorem~6.10]{GM-AffComp13} Let $V$ be a Banach space.
	The following conditions are equivalent:
	\ben
	\item
	$V$ is an Asplund Banach space.
	\item The flow
	$(\Theta^{op}, B^*)$ is a HNS system. %
	\item $\E$ is a HNS-semigroup.
	\een
\end{thm}
\begin{proof}
	The assertions are immediate for $V=\{0\}$. Suppose that $V\ne\{0\}$.

	(1) $\Rightarrow$ (2). By Fact~\ref{f:Asp}, $B^*$ is $(w^*,norm)$-fragmented.
	The adjoints are norm contractions, and the norm uniformity is finer
	than the weak-star uniformity on $B^*$. Thus their action on $B^*$ is
	HNS by Lemma~\ref{d:HNS}(2).

	(2) $\Rightarrow$ (1)
	By Fact \ref{f:Asp} we have to show that $B$ is a fragmented family for $B^*$.
	Choose a vector $v \in S_V$.
	Since $\Theta^{op}$ is a fragmented family of self-maps
	on $B^*$ and as $v\colon B^* \to \R$ is uniformly continuous we get that
	the system $v \Theta^{op}=\Theta v$
	of maps from $B^*$ to $\R$ is also
	fragmented. Now recall that $\Theta v=B$ by Lemma \ref{l:transit}(1).

	(2) $\Rightarrow$ (3). Since $\E=E(\Theta^{op},B^*)$, apply
	Lemma~\ref{l:HNS-prop}(2).

	(3) $\Rightarrow$ (2):
	$\Lambda(\E)=\Theta^{op}$ (Lemma \ref{l:transit}(5)) and $\E$ is a HNS-semigroup.
	So, $(S,\E)$ is HNS by Lemma \ref{l:HNS-prop}(3)
	with $S=\Theta^{op}$.
	Take $\psi \in B^*$ with $||\psi||=1$.
	The map $q\colon  \E \to B^*, \ p \mapsto p \psi$ defines
	a continuous homomorphism of $\Theta^{op}$-systems. By Lemma
	\ref{l:transit}(4), we have $\E \psi=B^*$. So $q$ is onto. Now observe that
	the HNS property is preserved by factors of $S$-systems
	(Lemma \ref{l:HNS-prop}(1)).
\end{proof}

\begin{cor} \label{c:RNisHNS}
	Every weakly Asplund representable compact $S$-space is HNS.
\end{cor}
\begin{proof}
Apply Theorem~\ref{t:Bomba}(1). More directly, restrict the adjoint
contractions of Theorem~\ref{t:F-semig} to the image of $X$ in a
weak-star dual ball. This also works for noncompact $X$ with the
induced uniformity. See also \cite[Lemma~9.8(1)]{GM-hns06}.
\end{proof}

For the group case of the following theorem see \cite[Theorem~9.12]{GM-hns06}.

\begin{thm} \label{t:AspF}
	Let $X$ be a compact $S$-space. For $f \in C(X)$
	 TFAE:
	\begin{enumerate}
\item $f$ comes from a weakly Asplund representable factor of $X$,
		\item $f$ comes from a HNS factor of $X$;
\item $f\in\Asp_{s.c}(X)$, i.e., $fS$ is fragmented on $X$
(Definition~\ref{d:AspFunct}),
\item The cyclic $S$-factor $X_f$ is weakly Asplund representable,
		\item $X_f$ is HNS.

\end{enumerate}
For a jointly continuous action one may use strongly continuous
representations in (1) and (4) and $\Asp(X)$ in (3).
\end{thm}
\begin{proof}
By Theorem~\ref{t:Bomba}, (1) implies (2), which gives (3) by
pullback. Conversely, (3) gives a weak Asplund representation of
$fS^1$ by Definition~\ref{d:AspFunct}. Hence (4) follows from
Proposition~\ref{Appr=Repr}(2).

Clearly (4) implies (1) and (5), and (5) gives (2). For a jointly
continuous action use Theorem~\ref{t:general}(a) in the same argument.
\end{proof}

\begin{cor}\label{c:Asp-algebras}
For every $S$-space $X$, both $\Asp_{s.c}(X)$ and $\Asp(X)$ are
uniformly closed $S$-invariant subalgebras of $C(X)$.
\end{cor}
\begin{proof} Since HNS is closed under products and subsystems we may
use Remark~\ref{r:univ} and Lemma~\ref{l:classes}(1).
\end{proof}

\sk
The next theorem is due to Glasner and Megrelishvili
\cite[Theorem~6.11]{GM-AffComp13}, using ideas from \cite{GMU08}.

\begin{thm} \label{t:metr-W}
	Let $V$ be a Banach space and $\E=\E(V)$ its enveloping semigroup.
	Consider the following assertions.
	\ben
	\item
	$V$ is a separable Asplund space.
	\item
	$\E$ is homeomorphic to the Hilbert cube $[-1,1]^{\N}$.
	\item
	$\E$ is metrizable.
	\een
	For every $V$, (1) and (3) are equivalent. If $V$ is infinite-dimensional,
	then (2) is also equivalent to them.
\end{thm}
\begin{proof} %

	(1) $\Rightarrow$ (3). Since $V$ is separable and Asplund, $V^*$ is
	separable. Choose norm-dense sequences $(v_n)$ in $B$ and $(\psi_m)$
	in $B^*$. By Lemma~\ref{l:W=E}(2), $\E$ is the weak-star operator
	closure of the convex set of adjoint contractions. It is therefore
	compact and convex. The continuous affine coordinates
	$p\mapsto (p\psi_m)(v_n)$ separate its points by norm density and
	contractivity. They embed $\E$ affinely into $\R^{\N\times\N}$.

	For infinite-dimensional $V$, choose $\psi\in S_{V^*}$.
	By Lemma~\ref{l:transit}(4), $p\mapsto p\psi$ maps $\E$ affinely
	onto $B^*$. Hence $\E$ has infinite affine dimension, and
	Keller's theorem \cite[p.~100]{BP} gives (2).

	(2) $\Rightarrow$ (3) follows from the metrizability of the Hilbert cube.

	(3) $\Rightarrow$ (1). The case $V=\{0\}$ is immediate. Otherwise
	$\E$ is an HNS-semigroup by Lemma
	\ref{t:F}(3). Now Theorem \ref{t:F-semig} implies that $V$ is
	Asplund. It is also separable; indeed, by Lemma
	\ref{l:transit}(4), $B^*$ is a continuous image of $\E$, so that
	$B^*$ is also $w^*$-metrizable, which in turn yields the separability of $V$.
\end{proof}

\begin{thm} \label{t:GMUnew} \cite[Theorem~6.12]{GM-AffComp13}
	Let $X$ be a compact %
	$S$-system.  Consider the following assertions:
	\bit
	\item [(a)] $E(X)$ is metrizable.
	\item [(b)]  $(S,X)$ is HNS.
	\eit
	Then:
	\ben
	\item \emph{(a) $\Rightarrow$ (b)}.
	\item
	If $X$, in addition, is metrizable then \emph{(a) $\Leftrightarrow$ (b)}.
	\een
\end{thm}
\begin{proof}
(1) For each $f\in C(X)$ the compactum
$\cls_p(fS)=\{f\circ p:p\in E(X)\}$ is a continuous image of
$E(X)$, hence metrizable. The pointwise closure of each countable
subfamily is a closed subspace of this compactum. Thus $fS$ is
fragmented by Lemma~\ref{NamiokaDuality2}, so $X$ is HNS.

(2) Conversely, let $X$ be compact metrizable and HNS.
Choose a sequence $(f_n)$ in $C(X)$ separating points. Each $f_nS$
is fragmented and norm separable, since $C(X)$ is separable.
By the same lemma each $\cls_p(f_nS)$ is metrizable. Now
\[
 E(X)\longrightarrow\prod_n\cls_p(f_nS),\qquad
 p\longmapsto(f_n\circ p)_n
\]
is a continuous injection, hence an embedding.

Alternatively, represent $X$ on a separable Asplund space $V$
by Theorem~\ref{t:Bomba}(2), rescaling the dual map into $B_{V^*}$.
Then $E(S,B_{V^*})$ is a closed
subsemigroup of the metrizable $\E(V)$ by Theorem~\ref{t:metr-W},
and restriction maps it onto $E(X)$ by Lemma~\ref{l:Env-all}(3).
\end{proof}

For jointly continuous group actions the following result is
\cite[Theorem~1.2]{GMU08}. The separately continuous formulation follows
from Theorems~\ref{t:GMUnew} and~\ref{t:Bomba}.

\begin{thm} \label{t:GMU08} \label{t:GMU}
A compact metric $G$-space $X$ with a jointly continuous action is
Asplund representable iff $E(X)$ is metrizable, equivalently iff
$(G,X)$ is HNS. For a separately continuous action the same holds
with weak Asplund representability.
\end{thm}

\sk

\begin{defin} \label{d:un-def}
Let $X$ be an $S$-space with a saturated uniformity $\mu$
(so the translations are uniformly continuous).
	\begin{enumerate}
		\item %
Let $Y$ be a nonempty subset of $X$, not necessarily $S$-invariant. We say that
		a point $y_0\in Y$ is a {\em point of equicontinuity of $Y$\/} (notation:
		$y_0 \in Eq(Y)$) if for every entourage $\eps\in \mu$, there is a
		neighborhood $U$ of $y_0$ in the subspace $Y$ such that $(s y_0,s y)\in \eps$ for
		every $y \in U$ and $s\in S$.
		The $S$-space $X$ is {\it equicontinuous} if $Eq(X)=X$.
		\item
		The subset $Y$ is {\em almost equicontinuous\/} (AE for short)
		if $Eq(Y)$ is dense in $Y$.
		\item
		We say that the $S$-space $X$ is {\em hereditarily almost
equicontinuous\/} (HAE for short)\index[t]{hereditary almost equicontinuity (HAE)} if every nonempty closed
		subspace $Y$ of $X$ is AE.
	\end{enumerate}
\end{defin}

\begin{prop} \label{p:minNS}
	Minimal non-sensitive $G$-systems are equicontinuous.
\end{prop}
\begin{proof}
	Let $x\in X$ and $\eps\in\mu$. By nonsensitivity there is a nonempty
	open $U\subset X$ such that $hU$ is $\eps$-small for every $h\in G$.
	By minimality choose $g\in G$ with $gx\in U$. Then $g^{-1}U$ is a
	neighborhood of $x$ and each translate $h(g^{-1}U)=(hg^{-1})U$
	is $\eps$-small. Hence $x$ is a point of equicontinuity.
\end{proof}

The following observation is easy.

\begin{lem} \label{l:ContPointsV}
	Let $V$ be a Banach space, $S$ a submonoid of $\Theta^{op}$ and $X$
	a compact $S$-subspace of $V^*$ with the weak-star topology $\tau$.
	Every point of continuity $x_0$ of the identity map
	$(X,\tau)\to(X,\mu_{\|\cdot\|})$ is a point of equicontinuity of
	the action on $X$ and of its translation family on each subset $Y$
	containing $x_0$.
\end{lem}

\sk
Every HAE system is HNS. For compact metrizable systems the converse
holds as well. For jointly continuous group actions see
\cite[Theorem~9.14]{GM-hns06}. The extension to continuous semigroup
actions with HAE tested on all closed subsets is stated in \cite[\S6.4]{GMU08}.

\begin{thm}
	\label{t:GMU2}
	For a compact metric $S$-space $X$ the following conditions are
	equivalent:
	\begin{enumerate}
\item $(S,X)$ is weakly Asplund representable,
		\item $X$ is HAE;
		\item $X$ is HNS;
		\item for any compatible metric $d$ on $X$ the metric
		$d_S(x,y):=\sup_{s\in S}d(sx,sy)$ defines a separable topology on $X$.
\end{enumerate}
Here $d_S\ge d$ since $e$ acts as the identity. For a jointly continuous
action the representation in (1) may be chosen strongly continuous.
\end{thm}
\begin{proof}
Theorem~\ref{t:Bomba}(2) gives (1) $\Leftrightarrow$ (3).
By Remark~\ref{r:Bairly} applied on each nonempty closed subset,
the translation family is fragmented iff $X$ is HAE.

By Lemma~\ref{d:HNS}, (3) means that the identity map
$(X,d)\to(X,d_S)$ is fragmented. Hence (4) follows from
Lemma~\ref{fr-sep-0}. Conversely, fix $\varepsilon>0$. By (4)
countably many closed $d_S$-balls of radius $\varepsilon/3$ cover $X$.
They are closed also in $(X,d)$, since $d_S$ is a supremum of
continuous functions. By the Baire theorem, on every nonempty
closed $A\subseteq X$ one of these balls has nonempty relative
interior in $A$. This gives the required fragment of $A$.
	\end{proof}

\begin{prop} \label{p:metrAlg} (cf.~\cite[Proposition~6.13]{GM-AffComp13})
	Let $S$ be a semitopological monoid and $\a\colon S\to P$ a right topological semigroup compactification.
	\ben
	\item If $P$ is metrizable then $P$ is a HNS-semigroup and the system $(S,P)$ is HNS.
	\item Let
	$V \subset C(S)$ be an %
m-introverted closed subalgebra of $C(S)$. If $V$ is separable then
$V\subseteq\Asp_{s.c}(S)$. In particular, $V\cap\RUC(S)\subseteq\Asp(S)$.
	\een
\end{prop}

\begin{proof} (1)  By Lemma \ref{t:F}(3), $P$ is a HNS-semigroup. By Lemma \ref{l:HNS-prop}(3), the system $(S,P)$ is HNS.

	(2)
	By Fact \ref{f:adm}(1), the algebra $V$ induces a semigroup compactification $S \to P$. Since $V$ is separable, $P$ is metrizable.
So by (1), $(S,P)$ is HNS. Apply Definition~\ref{d:AspTameComes}
and Lemma~\ref{l:classes}(1).
\end{proof}

In \cite[Proposition~6.13]{GM-AffComp13} the notation $\Asp(S)$
denotes the separately continuous class $\Asp_{s.c}(S)$ used here.
The qualification in (2) is essential. In the example on
p.~\pageref{ex:WAP-not-RUC} the identity
$S=\Theta(\ell_2)_s\to P=\Theta(\ell_2)_w$ is a semigroup
compactification. Indeed, $P$ is compact metrizable in the weak
operator topology and multiplication is separately continuous.
Thus the pullback of $C(P)$ is a separable m-introverted closed
subalgebra of $C(S)$ by Fact~\ref{f:adm}(1). It contains the function
$T\mapsto\langle Te_1,e_1\rangle$, which is not in $\RUC(S)$.

If $\a\colon S\to P$ is a right topological semigroup compactification
of the monoid $S$, then $\a(e)$ is the identity of $P$. By
Lemma~\ref{l:Env-all}(4), $p\mapsto\lambda_p$ identifies $P$ with
$E(S,P)$, and evaluation at $\a(e)$ is the inverse. Conversely,
every Ellis compactification $S\to E(S,X)$ is a right topological
semigroup compactification (Remark~\ref{r:env=crtadm}).

\begin{cor}\label{3-classes}
	For a semitopological monoid $S$ the following classes coincide up to
	equivalence of compactifications. For groups see \cite[Corollary~6.7]{GMU08}.
	\begin{enumerate}
		\item
		Metrizable enveloping semigroups of
		$S$-systems.
		\item
		Enveloping semigroups of HNS (HAE) metrizable
		$S$-systems.
		\item
		Metrizable right topological
		semigroup compactifications of $S$.
	\end{enumerate}
\end{cor}
\begin{proof}
	Every compactification in (1) belongs to (3). In (3), $P$ is a
	metrizable HNS $S$-system by Proposition~\ref{p:metrAlg}(1),
	hence HAE by Theorem~\ref{t:GMU2}. Since $E(S,P)\cong P$, this gives
	(2). Finally, (2) implies (1) by Theorem~\ref{t:GMUnew}(2).
\end{proof}

\subsection*{Exercises}

\begin{exer}\label{ex:DFJP-distance}
Let $\emptyset\ne F\subseteq B_{C(X)}$ be as in Theorem~\ref{t:general}. For the original construction of
Lemma~\ref{l:DFJP} put $\a(x)=j^*\delta_x$. Show that for every $n\ge1$
\[
 \rho_F(x,y)\le\|\a(x)-\a(y)\|
 \le 2^n\rho_F(x,y)+2^{1-n},\qquad
 \rho_F(x,y)=\sup_{f\in F}|f(x)-f(y)|.
\]
Deduce that $\a$ is norm continuous iff $F$ is equicontinuous.
\end{exer}

\begin{exer}\label{ex:Hilbert-kernels}
Let $S$ be a compact semitopological monoid. Show that $S$ embeds
as a topological semigroup into $\Theta_w(H)$ for some Hilbert space
$H$ iff there is a family of separately continuous real positive
semidefinite kernels $k$ on $S$ with the following properties.
\ben
\item For every $s\in S$ the kernel
$(x,y)\mapsto k(x,y)-k(sx,sy)$ is positive semidefinite.
\item For $x\ne y$ in $S$ some $k$ satisfies
$k(x,x)+k(y,y)-2k(x,y)>0$.
\een
If $S$ is metrizable, show that one kernel suffices.
Compare Question~\ref{q:Hchar}(2) and Lemma~\ref{l:Hilbsem}.
\end{exer}

\begin{exer}\label{ex:HNS-step}
Let $T$ be the shift $(Tz)(j)=z(j+1)$ on $\{0,1\}^{\Z}$ and
let $X$ be the orbit closure of the sequence $x$ with $x(j)=0$
for $j<0$ and $x(j)=1$ for $j\ge0$.
\ben
\item Describe $X$ and show that it is HNS and HAE.
\item Describe the enveloping semigroup $E(X)$, including its multiplication.
\item Show that $(X,T)$ is Asplund representable but is not
reflexively representable.
\een
\end{exer}

\section*{Notes to Chapter~\thechapter}

In 1974 W.J.~Davis, T.~Figiel, W.B.~Johnson and A.~Pe\l{}czy\'nski
\cite{DFJP} proved that every weakly compact operator factors through
a reflexive Banach space. The key to the equivariant version is simple.
A contraction preserving the given set remains contractive for
each new norm. For the Asplund version see M.~Fabian
\cite{Fa}. The normalization of \AA.~Lima, O.~Nygaard and E.~Oja
\cite{LNO} allows us to work with the two unit balls.

For separately continuous pairings J.-L.~Krivine and B.~Maurey
\cite[Theorem~II.3]{KMa} obtained the reflexive factorization in
the compact metrizable case. Y.~Raynaud \cite[Proposition~1.1]{Rayn}
extended it to arbitrary compact spaces (see Theorem~\ref{t:ReflDuality}).

A.~Shtern \cite{Sht} proved that every compact semitopological
semigroup admits a faithful representation by contractions on a
reflexive Banach space. In \cite{Me-FRepres03} I studied
representations of WAP and Asplund functions on $G$-spaces.
In our joint work with E.~Glasner
\cite{GM-hns06,GM-rose12,GM-AffComp13,GM-Event-tame16} the use of
invariant families of functions led to representation theorems
for HNS and tame systems.

For compact groups J.~de Vries \cite[Corollary~3.17]{Vr-Stek84}
obtained a unitary linearization for compact metrizable $G$-spaces.
For an approach via approximation by metrizable systems see
\cite{Me-sing89,GM-hns06}. Theorem~\ref{t:Eucl} uses the regular
representation directly.

W.~Rudin's examples \cite{R} of wap functions which are not uniform
limits of Fourier--Stieltjes transforms yield a negative answer to
T.~Downarowicz's question on Hilbert representability of reflexively
representable cascades \cite{Me-Hilb08}. E.~Glasner and B.~Weiss
\cite{GW-hilb} obtained recurrent examples. The two kinds of factors
in their structure theorem behave differently. Compact group-factors
preserve Hilbert representability, whereas collapsing a single closed
set can destroy it (Proposition~\ref{p:Hilb-compact-factor} and
Theorem~\ref{t:Hilb-cascade-factor}). The latter construction was
suggested by the example of D.R.~MacIver with OpenAI Codex
\cite{MacIverHilbert26}.

For an infinite-dimensional Hilbert space $H$, V.V.~Uspenskij
\cite{Us-un,Usp-comp} identified the Roelcke compactification of
$U(H)$ with $\Theta_w(H)$. This gives an important example of a
strongly Eberlein group. As conjectured by V.~Pestov, every wap
function on $H_+[0,1]$ is constant \cite{Me-Rup01}.

In joint work with E.~Glasner and V.V.~Uspenskij
\cite[Theorem~1.2]{GMU08} we proved that a compact metrizable
$G$-system is Asplund representable iff its enveloping semigroup
is metrizable. Compare the answer to Question~\ref{q:Hchar}(1).
\chapter{Some advantages of actions on low complexity Banach spaces}\label{ch:low-complexity}

Continuing to explore fragmentability property in Banach and locally convex spaces,
we give some additional applications in this chapter. First we give a slightly generalized version of Ryll-Nardzewski's fixed point theorem with application in a locally convex version of Asplund spaces. Also we establish left amenability of $\Asp(G)$. Next, in Section \ref{s:light} we examine several cases when, roughly speaking, weak (or, weak-star) implies strong.

\sk
\section{A generalization of Ryll-Nardzewski's fixed point theorem}\label{Sec-fp}

In this section we follow mainly \cite{GM-fixp12}.
As in Section~\ref{s:HNS}, $S$ is a semitopological monoid with
identity $e$ and its actions are unital and separately continuous
unless otherwise stated. We specify joint continuity when it is needed.
All systems and subsystems considered in connection with fixed points
are assumed to be nonempty.

We study the relevance of nonsensitivity to fixed point theory in
affine dynamical systems.
We prove a fixed point theorem which extends Ryll-Nardzewski's theorem and some of its generalizations.
Using the theory of hereditarily nonsensitive dynamical systems we
establish left amenability of $\Asp(G)$,
the algebra of Asplund functions on a topological group $G$ (which contains
the algebra $\WAP(G)$ of weakly almost periodic functions).
In contrast to $\WAP(G)$
where the invariant mean is unique,
for some groups (including the integers)
there are uncountably many invariant means on $\Asp(G)$.
Finally we observe that dynamical systems in the larger class of tame $G$-systems need not admit an invariant probability measure.

Let $\xi$ be a uniform structure on an $S$-system $X$. We say that the action of $S$ on $X$
(or, just $X$, or $S$, where the action is understood) is $\xi$-\emph{distal}
if every pair $x, y$ of distinct points in $X$ is $\xi$-distal, i.e.,
there exists an entourage $\eps \in \xi$ such that
$
(sx,sy) \notin \eps \ \ \forall s \in S.
$
We recall the following affine version of the fixed point theorem
of Ryll-Nardzewski \cite[Theorem~3]{Ryll}
(see also \cite[Theorem~0.1]{GM-fixp12}).

\begin{thm} \label{Ryll-Na}
	\emph{(Ryll--Nardzewski)}
	Let $V$ be a locally convex vector space with its natural uniform
	structure $\xi$, and let $Q$ be a weakly compact convex subset of $V$.
	Assume that
	\ben
	\item $Q$, with its relative weak topology, is an affine $S$-system.
	\item $S$ is $\xi$-distal on $Q$.
	\een
	Then $Q$ contains a fixed point.
\end{thm}

In the special case where $Q$ is compact already in the $\xi$-topology,
the two topologies on $Q$ coincide and we obtain Hahn's fixed point
theorem (see \cite[p.~290]{GM-fixp12}). %

The main step is to lift distality from $\xi$ to the weak topology
on a suitable minimal subsystem. In Lemma~\ref{lifting} we use
nonsensitivity for this purpose. The existence of an invariant
measure then follows from a theorem of H.~Furstenberg
\cite{Furst63}.

\begin{thm} \label{Furst}
	\emph{(Furstenberg)}
	Every distal compact dynamical system admits an invariant probability measure.
\end{thm}

We recall how to pass from groups to monoids in Theorem~\ref{Furst}.
Now let $X$ be a distal compact $S$-system. By Theorem~\ref{t:E}(2),
$E(S,X)$ is a group. Its identity is $\id_X$ since $ex=x$.
Thus every $\lambda_s$ is a continuous bijection of $X$ onto itself
and hence a homeomorphism. Let $H$ be the subgroup of $\Homeo(X)$
generated by the translations $\lambda_s$, $s\in S$.
Since $\{\lambda_s:s\in S\}\subseteq H\subseteq E(S,X)$, we have
$E(H,X)=E(S,X)$. Endow $H$ with the discrete topology.
Then the action of $H$ on $X$ is jointly continuous and distal.
An $H$-invariant probability measure on $X$ is also $S$-invariant.
See also Namioka's fixed point theorem \cite[Theorem~4.1]{Na72}.

For a map $\a\colon (X,\tau)\to(M,\xi)$ into a uniform space, we say
that $X$ is $(\tau,\xi)$-\emph{nonsensitive} with respect to $\a$
if for every $\eps\in\xi$ there exists a nonempty open subset
$O\subset X$ such that $\a(O)$ is $\eps$-small.
This is Definition~\ref{d:sens-new} applied to the singleton
$\{\a\}$ (see also Lemma~\ref{l:HNS=fragm}).
When $\tau$ is understood we simply say $\xi$-nonsensitive.
In what follows we require no continuity of $\a$ or of the action
on the auxiliary uniform space $M$.

The following lifting lemma strengthens a result of Hansel and
Troallic \cite{Ha-Tr} which in turn was inspired by a technique developed by
Veech \cite{Veech}.

\begin{lem} \label{lifting}
	Let $X$ be a compact minimal $S$-system with its unique compatible
	uniform structure $\mu$.
	Assume that $X$ is $\xi$-nonsensitive (e.g., $\xi$-fragmented) with
	respect to an $S$-map $\a: X \to M$ into a uniform
	space $(M,\xi)$, where the semigroup action of $S$ on $M$ is $\xi$-distal.
	Then every pair $(x,y)$ in $X$ with distinct images $\a(x) \neq \a(y)$
	is $\mu$-distal.
	In particular, if $\a$ is injective then the $S$-action on $(X,\mu)$ is distal.
\end{lem}

\begin{proof}
Let $x,y$ be proximal with $\a(x)\ne\a(y)$. Choose an entourage
$\eps\in\xi$ with $(s\a(x),s\a(y))\notin\eps$ for all $s\in S$
and a nonempty open set $O\subset X$ such that $\a(O)$ is $\eps$-small.
Choose a net $(s_i)$ in $S$ with $s_ix\to z$ and $s_iy\to z$.
By minimality choose $t\in S$ with $tz\in O$. Then eventually
$ts_ix,ts_iy\in O$, contrary to the choice of $\eps$ since $\a$ is equivariant.
\end{proof}

\begin{defin} \label{d:afpt}
	A
	(not necessarily compact) $S$-system $X$ has the
	\emph{affine fixed point (a.f.p.) property} if every affine
	$S$-compactification $\phi\colon X\to Q$ admits a fixed point in $Q$.

	If $X$ is compact and admits an $S$-invariant probability measure,
	then $X$ has the a.f.p. property. Indeed, the barycenter map
	$b\colon P(X)\to Q$ sends such a measure to a fixed point
	(Corollary~\ref{c:bar} and Proposition~\ref{bar}(2)(a)).
	Conversely, if $X$ is compact and WRUC-compatible, then
	$\delta\colon X\to P(X)$ is an affine $S$-compactification
	by Proposition~\ref{bar}(2)(b). Hence the a.f.p. property implies
	the existence of an $S$-invariant probability measure on $X$.
	Recall that joint continuity of the action on a compact $X$
	is sufficient for WRUC-compatibility (Remark~\ref{r:WRUC}(a)).
\end{defin}

\begin{thm} \label{afpt}
	Let $(X,\tau)$ be a compact $S$-system and $(M,\xi)$
	a uniform space equipped with a semigroup action of $S$.
	Suppose
	\ben
	\item
	There exist a compact subsystem $Y\subset X$ and an injective
	$S$-map $\a\colon Y\to M$ such that, with respect to $\a$,
	$Y$ is $(\tau,\xi)$-fragmented, or $Y$ is minimal and
	$(\tau,\xi)$-nonsensitive.
	\item
	The action of $S$ on $\a(Y)$ is $\xi$-distal.
	\een
	Then $X$ admits an $S$-invariant probability measure and hence
	has the affine fixed point property.
\end{thm}

\begin{proof}
	In the first case pass to a minimal subsystem of $Y$ and restrict
	$\a$ to it. Since fragmentability is hereditary
	(Lemma~\ref{simple-fr}(3)), in either case we may assume that $Y$
	is minimal and $(\tau,\xi)$-nonsensitive with respect to $\a$.
	Applying Lemma~\ref{lifting} to the injective $S$-map
	$\a\colon (Y,\tau)\to(\a(Y),\xi)$, we see that $Y$ is distal
	for its compact topology. By Theorem~\ref{Furst}, $Y$ admits
	an $S$-invariant probability measure. Its image under the inclusion
	$Y\hookrightarrow X$ is an $S$-invariant probability measure on $X$.
	The a.f.p. property follows as in Definition~\ref{d:afpt}.
\end{proof}

By
Lemma \ref{l:fr} every weakly compact set is fragmented in a locally convex space. Hence, the following result
is indeed a generalization of Ryll-Nardzewski's
fixed point theorem.

\begin{thm} \label{general-fpt} (Generalized Ryll--Nardzewski fixed point theorem)

	Let $\tau_1$ and $\tau_2$ be two locally convex topologies on a vector
	space $V$ with their uniform structures $\xi_1$ and $\xi_2$ respectively.
	Let $Q$ be a $\tau_1$-compact convex subset of $V$ which, with its
	relative $\tau_1$-topology, is an affine $S$-system.
	Let $X$ be a nonempty $S$-invariant $\tau_1$-closed subset of $Q$
	such that
	\ben
	\item
	With respect to the identity map $(X,\tau_1)\to (X,\xi_2|_X)$,
	$X$ is either $(\tau_1,\xi_2)$-fragmented, or $X$ is minimal and
	$(\tau_1,\xi_2)$-nonsensitive.
	\item
	The $S$-action is $\xi_2$-distal on $X$.
	\een
	Then $Q$ contains a fixed point.
\end{thm}
\begin{proof}
By Theorem~\ref{afpt}, applied to the inclusion
$(X,\tau_1)\to(Q,\xi_2)$, there exists an $S$-invariant probability
measure on $X$. Its barycenter in $Q$ is fixed by $S$ since the
translations on $Q$ are continuous and affine.
\end{proof}

\begin{cor} \label{old-res}
	Theorem \ref{general-fpt}
	includes in particular the following results:
	\ben
	\item
	Ryll-Nardzewski's theorem \ref{Ryll-Na}.
	\item
	Furstenberg's theorem~\ref{Furst} and its generalization by
	Namioka \cite[Theorem~4.1]{Na72}. A compact affine $S$-system
	containing a compact distal subsystem has a fixed point.
	\item
Veech's theorem \cite[Corollary~2.5]{Veech} and its locally convex
version due to Namioka \cite[p.~361]{Veech}. In Theorem~\ref{Ryll-Na}
it suffices to assume $\xi$-distality on a nonempty weakly compact
$S$-invariant subset $X$ of $Q$.
	\item
	Namioka-Phelps' theorem \cite[p.~745]{NP}.
	Let $V$ be an Asplund Banach space and $Q\subset V^*$ a
	weak$^*$ compact convex subset. If $Q$, with its weak$^*$ topology,
	is a norm-distal affine $S$-system, then $Q$ has a fixed point
	\emph{(see also Definition~\ref{NP}, Corollary~\ref{c:NP}
	and Remark~\ref{NP-extent} below)}.
	\item
	Assume in the hypotheses of Theorem \ref{general-fpt} that condition
	(1) is replaced by
	\sk
	\bit
	\item
	[($\star$)] $X$ is $\xi_2$-separable (or, more generally,
	uniformly Lindel\"{o}f with respect to $\xi_2$) and there exists
	a base for $\xi_2|_X$ consisting of $\tau_1$-closed subsets of $X\times X$.
	\eit
	\sk
	Then $Q$ contains a fixed point.
	\een
\end{cor}
\begin{proof}
	(1) Take $X=Q$, $\tau_1$ the weak topology of $V$ and $\tau_2$
	its original topology. Apply Lemma~\ref{l:fr} and
	Theorem~\ref{general-fpt}.

	(2) For Namioka's theorem let $X$ be the given compact distal
	subsystem of $Q$. Take $\tau_1=\tau_2$ equal to the topology of
	the ambient locally convex space. Then $X$ is
	$(\tau_1,\xi_2)$-fragmented and the action on $X$ is $\xi_2$-distal.

	For Theorem~\ref{Furst}, let $X$ be a distal compact $S$-system.
	Apply the preceding assertion to $Q=P(X)\subset (C(X)^*,w^*)$
	and its distal subsystem $\delta(X)$, taking the acting monoid
	with the discrete topology. Indeed, the individual translations
	on $P(X)$ are continuous, so $P(X)$ is an affine $S_d$-system.
	A fixed point of $P(X)$ is an $S$-invariant probability measure on $X$.
	Of course, this is not an independent proof of Theorem~\ref{Furst},
	since our proof of Theorem~\ref{general-fpt} relies on it.

	(3) As in (1), apply Lemma~\ref{l:fr} to the weakly compact
	invariant subset $X\subset Q$.

	(4) On $V^*$ take $\tau_1=w^*$ and $\tau_2$ the norm topology.
	By the uniform boundedness principle $Q$ is norm bounded.
	Hence $X=Q$ is (weak$^*$, norm)-fragmented by Fact~\ref{f:Asp}(3).

	(5) Since $(X,\tau_1)$ is compact Hausdorff, it is hereditarily
	Baire. Apply Lemma~\ref{l:unif-lind-fr} and Theorem~\ref{general-fpt}.
\end{proof}

\begin{remark} \label{rem} \
	\begin{enumerate}
		\item If the action on $Q$ is distal with respect to its
		compact topology, the existence of a fixed point follows
		without using Theorem~\ref{Furst}, either by Hahn's fixed point
		theorem or via Glasner's results using the concept of
		\emph{strong proximality}
		\cite{Gl-comp, Gl-book}. %

		\item Namioka and Phelps noticed \cite[p. 745]{NP}
		that Ryll-Nardzewski's theorem is not generally true in dual
		spaces $V^*$
		when the weak topology is replaced by the weak$^*$ topology.
		Thus the Asplund assumption in Corollary~\ref{old-res}(4)
		cannot be dropped in general.

		\item Case (5) of Corollary \ref{old-res}
		strengthens a result of Namioka \cite[Theorem 3.7]{Na-Isr}
		and covers the results of Hansel-Troallic \cite{Ha-Tr}.
		The latter, and also \cite[pp.~174--175]{Gra-Dug}, use the
		standard reduction to a countable acting semigroup and a
		separable invariant closed convex subset.
	\end{enumerate}
\end{remark}

\subsection{The dual system fixed point property and Namioka-Phelps spaces}\label{s:NP-fixed}

For a locally convex space $V$ denote by $\xi^*$ the uniformity on
$V^*$ of uniform convergence on bounded subsets of $V$.
For normed $V$ this is the norm uniformity. By the Alaoglu--Bourbaki
theorem every equicontinuous subset of $V^*$ is relatively weak$^*$
compact. If $V$ is barrelled, every weak$^*$ compact subset of $V^*$
is equicontinuous by the Banach--Steinhaus theorem
\cite[Ch.~III, \S 4.2]{Sch}.

\begin{defin} \label{d-fpp} \

	(a)\
	We say that
	a Banach space $V$ has the \emph{dual system fixed point property}
	if, for
	every semitopological monoid $S$, every convex weak$^*$ compact
	norm-distal affine $S$-system $Q \subset V^*$ has a fixed point.

	(b)\
	More generally,
	a locally convex space $V$ has the \emph{dual system fixed point property}
	if, for every semitopological monoid $S$, every weak$^*$ compact
	convex affine $S$-system $Q\subset V^*$ has a fixed point whenever
	(1) $Q$ is an equicontinuous subset of $V^*$
	and (2)
	$S$ is $\xi^*$-distal on $Q$.
	(If $V$ is barrelled, we may drop assumption (1).)
\end{defin}

For Banach spaces (a) and (b) coincide. In view of
Fact~\ref{f:Asp}(3) and Theorem~\ref{general-fpt} the following
locally convex version of the Asplund property is natural.

\begin{defin} \label{NP} \cite[Definition~4.1]{Me-FragmCont98}
	A locally convex space $V$ is called a \emph{Namioka-Phelps space},
	(NP)-space for short, if every equicontinuous
	subset $K$ in $V^*$ is (weak$^*$,$\xi^*$)-fragmented.
\end{defin}

It suffices to consider weak$^*$ compact equicontinuous sets.
Indeed, the weak$^*$ closure of an equicontinuous set is compact
and equicontinuous, and fragmentability is hereditary.

\begin{cor} \label{c:NP}
	Every (NP) locally convex space has the dual system fixed point property.
\end{cor}
\begin{proof}
	For $Q$ as in Definition~\ref{d-fpp}(b), apply
	Theorem~\ref{general-fpt} with $X=Q$, $\tau_1=\sigma(V^*,V)$
	and $\tau_2$ the topology of uniform convergence on bounded
	subsets of $V$. Indeed, $Q$ is equicontinuous, hence
	(weak$^*$,$\xi^*$)-fragmented by Definition~\ref{NP}.
\end{proof}

\begin{remark} \label{NP-extent}
	Recall that the class (NP) contains the following spaces
	(see \cite[Propositions~4.2--4.3, Corollary~4.5 and
	Proposition~4.6]{Me-FragmCont98}).
	\ben
	\item
	Asplund Banach spaces, in particular, reflexive Banach spaces.
	\item
	Fr\'echet differentiable
	spaces.
	\item
	Semireflexive locally convex spaces.
	\item
	Quasi-Montel (in particular, nuclear) spaces.
	\item
	Locally convex spaces $V$ for which $(V^*,\xi^*)$ is uniformly Lindel\"{o}f
	(equivalently, the strong dual of $V$ is a linear topological
	subspace of a product of separable normed spaces,
	by \cite[Proposition~3.8]{Me-FragmCont98}).
	\een
	The class (NP) is closed under subspaces,
	continuous bound covering linear images, products and locally
	convex direct sums \cite[Propositions~4.9, 4.10 and~4.12]{Me-FragmCont98}.
\end{remark}

\subsection{Hereditary nonsensitivity and invariant measures}
\label{Sec-HNS}

In Theorem \ref{general-fpt} and its prototype \ref{Ryll-Na}
an additional ``external" condition is imposed on the affine dynamical system $Q$.
The following proposition characterizes, in the case of a group
action, those affine dynamical systems which admit a fixed point.

\begin{prop} \label{prop-fp}
	Let $(Q,\tau)$ be a compact affine $G$-system, where $G$ is a
	group. Here and in Proposition~\ref{inv-m} separate continuity
	of the action suffices.
	Then the following conditions are equivalent:
	\ben
	\item $Q$ contains a fixed point.
	\item $Q$ contains a scattered
	compact subsystem.
	\item $Q$ contains a compact HNS subsystem.
	\item $Q$ contains an equicontinuous compact subsystem.
	\item $Q$ contains a distal compact subsystem.
	\item
	There exist a compact subsystem $Y\subset Q$, a uniform space
	$(M,\xi)$ with a $\xi$-distal action of $G$ and an injective
	$G$-map $\a\colon Y\to M$ such that, with respect to $\a$,
	$Y$ is $(\tau,\xi)$-fragmented, or $Y$ is minimal and
	$(\tau,\xi)$-nonsensitive.
	\item
	$Q$ contains a compact subsystem admitting an invariant probability measure.
	\een
\end{prop}
\begin{proof}
(1) $\Rightarrow$ (2) $\Rightarrow$ (3) A fixed point gives a
singleton subsystem. Every scattered compact system is HNS,
since every nonempty subset has a relatively isolated point.

(3) $\Rightarrow$ (4) A minimal subsystem of a compact HNS system
is nonsensitive, hence equicontinuous by Proposition~\ref{p:minNS}
(see also \cite[Lemma~9.2.3]{GM-hns06}).

(4) $\Rightarrow$ (5) Apply equicontinuity to the inverse
translations $g^{-1}$ to separate the translates of any two distinct
points by a common entourage. Here the group assumption is essential.

	(5) $\Rightarrow$ (6) Let $Y$ be a compact distal subsystem of
	$Q$. Take $M=Y$ with its compatible uniformity $\xi$ and
	$\a=\id_Y$.

	(6) $\Rightarrow$ (7) By Theorem~\ref{afpt} applied to $Y$,
	$Y$ admits an invariant probability measure.

	(7) $\Rightarrow$ (1) Let $Y\subset Q$ be a compact subsystem
	admitting an invariant probability measure. Its barycenter in
	$\overline{co}(Y)\subset Q$ is fixed by $G$
	(Proposition~\ref{bar}(2)(a)).
\end{proof}

\begin{prop} \label{inv-m}
	Every HNS compact $G$-system $X$ admits an invariant probability measure.
\end{prop}
\begin{proof}
A minimal subsystem of $X$ is equicontinuous by
Proposition~\ref{p:minNS}, hence distal. Apply Theorem~\ref{Furst}.
\end{proof}

In the remainder of this subsection $G$ is a topological group. Recall that the functions
in $\Asp(G)$ and $\Tame(G)$ come from compact HNS and tame
$G$-systems, respectively, with jointly continuous actions
(Definition~\ref{d:AspTameComes}).

A left translation invariant unital normed subspace $F\subset l_\infty(G)$
is said to be \emph{left amenable}
(see for example %
\cite{BJM})
if the space $M(F)$ of means on $F$ contains a $G$-fixed point,
called a \emph{left invariant mean}. If $F\subset\RUC(G)$, the
induced action on $M(F)$ is jointly continuous.
For the relation between invariant means and fixed point properties
of topological semigroups see T.~Mitchell~\cite{Mi}.
It is a classical result of Ryll-Nardzewski \cite[Theorem~4]{Ryll}
that $\WAP(G)$ is left amenable.%
\footnote{In fact, $\WAP(G)$ has a unique left invariant mean,
which is also right invariant \cite[Theorem~4]{Ryll}.}
We extend this result to $\Asp(G)$.

\begin{thm} \label{Asp-amen}
	For every topological group $G$ the algebra $\Asp(G)$ is left amenable.
\end{thm}
\begin{proof}
The Gelfand space $|\Asp(G)|$ is a compact HNS $G$-system
\cite[Theorems~7.6.6 and~9.9]{GM-hns06}. By Proposition~\ref{inv-m}
it admits an invariant probability measure $\mu$. Then
$f\mapsto\int\widehat f\,d\mu$ is a left invariant mean on $\Asp(G)$.
\end{proof}

In fact, for every semitopological group $G$ even $\Asp_{s.c}(G)$
is left amenable. Indeed, $\Asp_{s.c}(G)\subseteq\Asp(G_d)$, since
the action on each compact HNS system becomes jointly continuous
when $G$ is given the discrete topology. Restrict a left invariant
mean on $\Asp(G_d)$.

\begin{cor} \label{Ryll-wap}
	\emph{(Ryll-Nardzewski \cite[Theorem~4]{Ryll})}
	$\WAP(G)$ is left amenable.
\end{cor}
\begin{proof}
	Restrict a left invariant mean on $\Asp(G)$ to $\WAP(G)$
	(see Remark~\ref{r:sc-joint-classes}(3)).
\end{proof}

\begin{cor}\label{c:Asp-cyclic-fixed}
	For every $f\in\Asp(G)$ the cyclic affine $G$-compactification
	\[
	 \delta_f\colon G\to M(V_f),\qquad
	 V_f:=\overline{\operatorname{sp}}^{norm}(fG\cup\{\mathbf1\}),
	\]
	defined in Subsection~\ref{s:cyclAff}, admits a $G$-fixed point in $M(V_f)$.
\end{cor}
\begin{proof}
	Since $V_f\subseteq\Asp(G)$, restrict a left invariant mean
	on $\Asp(G)$ to $V_f$.
\end{proof}

\begin{remarks} \label{remarks} \

	(1) The example of Glasner and Weiss \cite[Theorem~3.7]{GW2}
	is a point transitive $\Z$-system $X$ with uncountably many
	minimal subsets. By \cite[Theorem~11.1 and Lemma~9.4.3]{GM-hns06},
	$X$ is HNS. Recall that a point transitive WAP system has
	a unique minimal subset (see \cite[\S12]{GM-hns06}).

	Let $\pi\colon |\Asp(\Z)|\to X$ be the factor map from the
	universal point transitive HNS $\Z$-system. The inverse images
	of the distinct minimal subsets of $X$ are pairwise disjoint
	nonempty compact HNS subsystems of $|\Asp(\Z)|$. By
	Proposition~\ref{inv-m} each supports an invariant probability
	measure. These measures are distinct. By the one-to-one
	correspondence between invariant probability measures on
	$|\Asp(\Z)|$ and invariant means on $\Asp(\Z)$, we conclude
	that $\Asp(\Z)$ has uncountably many invariant means.

	(2)\
	The group $G$ in Theorem \ref{Asp-amen} and Corollary \ref{Ryll-wap}
	cannot in general be replaced by a monoid. Indeed, even for finite
	monoids $\AP(S)$ need not be left amenable (cf.~\cite[p.~147]{BJM}).
	For example, let $S=\{e,a,b\}$ be the discrete monoid with identity $e$ and
	$as=a$, $bs=b$ for every $s\in S$. Then
	$\AP(S)=\WAP(S)=\Asp(S)=C(S)$, but left invariance of a mean
	$m$ would imply $m(f)=f(a)=f(b)$ for every $f\in C(S)$.
	The opposite monoid gives the analogous example for right amenability.

\end{remarks}

\sk
One may ask if Propositions \ref{prop-fp}, \ref{inv-m} and Theorem \ref{Asp-amen}
can be extended from HNS to tame dynamical systems.
The following counterexample shows that in general this is not the case.

\begin{examples} \label{ex:NoFixed} \cite[Example~3.1 and Corollary~3.2]{GM-fixp12} \
	\begin{enumerate}
\item There exist a two-generated discrete group $G$ and a tame
minimal compact metric $G$-system $X$ such that $P(X)$ has no fixed
point (equivalently, $X$ has no invariant probability measure).
\item For the same group $G$
the algebra $\Tame(G)$ is not left amenable.
\end{enumerate}

\end{examples}
\begin{proof}
On the real projective line $X=\mathbb P^1(\R)=\R\cup\{\infty\}$
take the group $G$ generated by $t\mapsto t+1$ and a rotation
through an angle $\a$ with $\a/\pi$ irrational. Give $G$ the
discrete topology. The rotation gives minimality. Both generators
preserve the circular order, so $X$ is tame
(see Theorem~\ref{t:CoisWRN} below). A probability measure invariant
under the translation must vanish on $[0,1)$ and all its integer
translates. Hence it is $\delta_\infty$, which the rotation does
not preserve.

For $x\in X$ the map $f\mapsto [g\mapsto f(gx)]$ embeds $C(X)$
equivariantly into $\Tame(G)$. A left invariant mean on $\Tame(G)$
would thus give an invariant probability measure on $X$.
\end{proof}

It follows from Example~\ref{ex:NoFixed} that even a separable
Rosenthal Banach space need not have the dual system fixed point
property. Indeed, let $X$ be the system in part (1).
By Proposition~\ref{p:tame-is-wruc2}(2), $X$ is WRUC-compatible.
Applying Theorem~\ref{t:aff-rep} below to the affine $G$-compactification
$\delta\colon X\to P(X)$, we obtain a separable Rosenthal Banach
space $V$ such that $P(X)$ is affinely $G$-isomorphic to a
weak$^*$ compact convex $G$-invariant subset $Q$ of $V^*$.
Since $G$ acts on $V$ by linear isometries, the induced action
on $Q$ is norm-distal. However, $Q$ has no $G$-fixed point.

\sk
\section{When does weak imply strong?}
\label{s:light}
\sk

\begin{defin} \label{d:light}
	\cite[Definition~2.4]{Me-OperTop01}, \cite[\S8, pp.~538, 540]{Me-FRepres03}
	Let $E$ be a l.c.s. and $\GL(E)$ the group of all continuous linear
	automorphisms of $E$.
	\begin{enumerate}
		\item We say that a subset $X$ of $E$ is a
		{\it light subset} if the weak topology on $X$ coincides with
		the topology inherited from $E$.
		\item Similarly, a subset $X$ of the dual $E^*$ is
		{\it weak-star light} if the weak-star topology on $X$ coincides
		with the topology inherited from the strong dual $E^*_\beta$,
		i.e., the topology of uniform convergence on bounded subsets of $E$.
		For a normed space $E$ the latter is the norm topology on $E^*$.
		\item For a normed space $E$, a subgroup $G$ of $\GL(E)$ is
		{\it light} if the weak and strong operator topologies coincide on $G$.
	\end{enumerate}
\end{defin}

For example, the unitary group $\Is(H)$ of a Hilbert space is light.
For a bounded amenable subgroup of $\GL(H)$ one can also use
an equivalent invariant Hilbert norm. More generally, for Banach
spaces $E$ with PCP (e.g., with RNP)
every bounded subgroup of $\GL(E)$ is light (Theorem~\ref{t:old}(2)).

The question of lightness of subgroups $G$ of $\GL(E)$ is closely
related to the classical problem of finding conditions under which
a weakly continuous group representation is strongly continuous.
From the extensive literature on this topic, we mention here
only \cite{Mo,Helmer80,Helmer81,LG2,La-points}.

Recall that a space $X$ is a \emph{Namioka space}%
\index{topological space!Namioka} if for every compact space $Y$
and every separately continuous map $f\colon X\times Y\to\R$
there is a dense set $D\subset X$ such that $f$ is jointly continuous
at every point of $D\times Y$. Every {\accent20 C}ech-complete space,
i.e., a space homeomorphic to a $G_\delta$-subset of a compact space,
is a Namioka space \cite[Theorem~1.2]{Na-jct}. This applies, in particular,
to locally compact Hausdorff spaces and Polish spaces
(see also Remark~\ref{r:comp}(2)).

\begin{prop}\label{p:Namioka-light} (cf.~\cite[Corollary~9.3]{La-points})
Let $V$ be a normed space and $G$ a subgroup of $\Is_w(V)$.
If $G$ with the relative weak operator topology is a Namioka space
(e.g., {\accent20 C}ech-complete), then $G$ is light.
\end{prop}
\begin{proof}
	Fix $v\in V$. The map
	\[
	 G\times (B_{V^*},w^*)\to\R,\qquad (g,\psi)\mapsto\psi(gv)
	\]
is separately continuous. By the Namioka property there exists
$g_0\in G$ such that this map is jointly continuous at every
$(g_0,\psi)$, $\psi\in B_{V^*}$.
By compactness of $(B_{V^*},w^*)$ we obtain
	\[
	 \|gv-g_0v\|=\sup_{\psi\in B_{V^*}}|\psi(gv)-\psi(g_0v)|
	 \longrightarrow 0 \quad (g\to g_0).
	\]
	For any $a\in G$, as $g\to a$ we have $g_0a^{-1}g\to g_0$ by
	continuity of left translations. Hence
	$\|gv-av\|=\|g_0a^{-1}gv-g_0v\|\to 0$.
	Thus every orbit map is norm continuous and $G$ is light.
\end{proof}

In many cases the geometry of the representation space suffices
to obtain lightness.

For a linear action of $G$ on a l.c.s. $X$ by continuous
automorphisms, a vector $z$ is \emph{weakly continuous}
(respectively, \emph{continuous}) if the orbit map $g\mapsto gz$
is continuous for the weak (respectively, original) topology of $X$.

\sk

Recall that a Banach space $V$ has the {\it Kadec property} if
the weak and norm topologies coincide on the unit sphere of $V$, i.e.,
the spheres are light. In this case, clearly, the linear isometry group
$\Is(V)$ is light. More generally, if $G\leq\GL(V)$ is {\it orbitwise light}
on $V$, i.e., %
all orbits $Gv$ are light in $V$, then $G$ is light.
For a nonlight isometry group see Remark~\ref{r:NotLight}.
Fragmentability often gives orbitwise lightness.

\begin{defin} \label{d:qTrans} \cite[p.~524]{Me-FRepres03}
Let a group $G$ act on a topological space $X$. Recall that $z$
is transitive if $\overline{Gz}=X$, and $X$ is minimal if every
point is transitive (Subsection~\ref{s:SemActIntro}).
We call $z$ \emph{quasitransitive} if $int(\overline{Gz})\ne\emptyset$.
Denote the set of such points by $qTrans(X)$. We say that $X$ is
\emph{quasiminimal} if $X=qTrans(X)$.
\end{defin}

Let $(X,\tau)$ be a topological space and $\U$ a uniformity on $X$.
Denote by $Cont(\tau,\U)$ the set of continuity points of the identity
map $\id_X\colon (X,\tau)\to (X,\U)$. If $\tau\subseteq top(\U)$,
we say that a subset $Y$ of $X$ is $(\tau,\U)$-\textit{light} if
$\tau|_Y=top(\U)|_Y$.

\begin{prop} \label{p:techn0} (cf.~\cite[Theorem~6.9]{Me-FRepres03})
	Let $(X,\tau)$ be a topological space and $\U$ a uniform structure
	on $X$. Let $\pi\colon G\times X\to X$ be a $\U$-uniformly
	equicontinuous action of a group $G$ with $\tau$-continuous translations.
	Suppose that $X$ is $(\tau,\U)$-fragmented.  %
	Then
	\begin{enumerate}
		\item $qTrans(X)\subseteq Cont(\tau,\U)$.
		\item If $\tau\subseteq top(\U)$, then every quasiminimal
		$G$-invariant subspace $Y$ of $X$ is $(\tau,\U)$-light.
		In particular, every orbit $Gz$ is $(\tau,\U)$-light.
		\item If $\tau\subseteq top(\U)$ and $X$ is minimal, then $X$
		is $(\tau,\U)$-light.
	\end{enumerate}
\end{prop}
\begin{proof}
	(1) Let $z\in qTrans(X)$ and $\eps\in\U$. Choose $\dl\in\U$
	such that $(gy_1,gy_2)\in\eps$ for every $(y_1,y_2)\in\dl$
	and $g\in G$. Since $A:=int(cl(Gz))$ is nonempty and $\tau$-open,
	fragmentability yields a nonempty $\tau$-open subset $W\subset A$
	which is $\dl$-small. Clearly, $W\cap Gz\neq\emptyset$.
	Choose $g_0\in G$ such that $g_0z\in W$. Then $g_0^{-1}W$ is a
	$\tau$-open neighborhood of $z$ and is $\eps$-small by the choice
	of $\dl$. Hence $z\in Cont(\tau,\U)$.

	(2) Apply (1) to $Y$ with the induced topology and uniformity.
	Indeed, fragmentability is hereditary (Lemma~\ref{simple-fr}(3)),
	and the restricted action is uniformly equicontinuous.
	Since $qTrans(Y)=Y$, the identity map from $(Y,\tau|_Y)$ to
	$(Y,\U|_Y)$ is continuous. The reverse continuity follows from
	$\tau\subseteq top(\U)$. In particular, take $Y=Gz$.

	(3) follows from (2) with $Y=X$.
\end{proof}

The following result generalizes \cite[Theorem~2.5]{Me-OperTop01}
with essentially the same proof.

\begin{prop} \label{p:techn}
	Let $(X,\tau)$ be a topological space and $\U$ a uniform structure
	on $X$. Let $\pi\colon G\times X\to X$ be an action of a left
	topological group $G$ on $X$
	and let $z\in X$. Assume the following.
	\begin{itemize}
		\item [(a)] For every $g\in G$ there exists a neighborhood $U$
		of $g$ such that $U^{-1}$ acts $\U$-uniformly equicontinuously.
		\item [(b)] There exists a neighborhood $V$ of the identity
		$e\in G$ such that $Vz$ is a $(\tau,\U)$-fragmented subset of $X$.
		\item [(c)] $\tilde{z} \colon G \to (X,\tau), g \mapsto gz$ is continuous. %
	\end{itemize} %
	Then $\tilde{z} \colon G \to (X,\U)$ is also continuous.
\end{prop}
\begin{proof}
	Fix $g_0\in G$ and $\eps\in\U$. Applying (a) at $g_0^{-1}$ we see
	that the $g_0$-translation is $\U$-uniformly continuous. By (a)
	at $e$ choose a neighborhood $U$ of $e$ such that $U^{-1}$ acts
	$\U$-uniformly equicontinuously. Hence so does $g_0U^{-1}$.
	Choose $\dl\in\U$ such that $(gx,gy)\in\eps$ for all
	$(x,y)\in\dl$ and $g\in g_0U^{-1}$.

	By (b) and heredity of fragmentability we may choose an open
	neighborhood $V\subseteq U$ of $e$ such that $Vz$ is
	$(\tau,\U)$-fragmented. There exists a $\tau$-open subset $W$
	of $X$ such that $Vz\cap W$ is nonempty and $\dl$-small. Then
	\[
	 \tilde z(V\cap\tilde z^{-1}(W))=Vz\cap W.
	\]
	Thus $V\cap\tilde z^{-1}(W)$ is nonempty and by (c) open in $G$.
	Choose $v_0\in V\cap\tilde z^{-1}(W)$ and set
	$p:=g_0v_0^{-1}$, $O:=p(V\cap\tilde z^{-1}(W))$.
	Since left translations in $G$ are homeomorphisms and $pv_0=g_0$,
	$O$ is an open neighborhood of $g_0$. Since $v_0\in V\subseteq U$,
	we have $p\in g_0U^{-1}$. Hence $\tilde z(O)=p(Vz\cap W)$
	is $\eps$-small, as required.
\end{proof}

\begin{remark} \label{r:2lcs}
	Let $\pi\colon G\times X\to X$ be an action of a locally compact
	topological group $G$ on a l.c.s. $X$ with its natural uniform
	structure $\U$ and weak topology $\tau$.
	\begin{enumerate}
		\item If $z\in X$ is a weakly continuous vector, then condition
		(b) of Proposition~\ref{p:techn} is satisfied. Indeed, for every
		compact neighborhood $U$ of $e$ the subset $Uz$ of $X$ is weakly
		compact, hence $(\tau,\U)$-fragmented by Lemma~\ref{l:fr}.
		\item Suppose that $X$ is barrelled (e.g., a Banach space),
		the translations are continuous and linear, and every vector
		$z\in X$ is weakly continuous. Then every compact subset $K$ of
		$G$ acts uniformly equicontinuously. Indeed, for every $z\in X$
		the set $Kz$ is weakly compact and hence bounded in $X$.
		By the principle of uniform boundedness the corresponding family
		of linear operators is equicontinuous, hence uniformly equicontinuous.
	\end{enumerate}
\end{remark}

\begin{thm} \label{t:LCweak-strong}
	Let $G$ be a locally compact topological group, $E$ a Banach space
	(more generally, a barrelled l.c.s.) and $h\colon G\to\GL(E)$
	a weakly continuous homomorphism. Then $h$ is strongly continuous.
\end{thm}
\begin{proof}
	Fix $z\in E$. For each $g\in G$ choose a compact neighborhood $U$
	of $g$. Since $U^{-1}$ is compact, Remark~\ref{r:2lcs}(2) gives
	condition (a) of Proposition~\ref{p:techn}. Condition (b) follows
	from Remark~\ref{r:2lcs}(1) and (c) holds by weak continuity of $h$.
	Thus $\tilde z$ is continuous.
\end{proof}

In fact, the action $G\times E\to E$ is jointly continuous.
Indeed, the translations corresponding to a compact neighborhood of
each $g\in G$ are equicontinuous and the orbit maps are continuous
(see also \cite[Corollary~9.4]{La-points}).

\begin{remark}\label{r:LC-nonlinear}
More generally, let a locally compact topological group $G$ act
locally uniformly equicontinuously on a l.c.s. $X$, even by nonlinear
maps. Then every weakly continuous vector $z$ is a continuous vector
(cf.~\cite[Remark~2.6]{Me-OperTop01}). Indeed, choose a symmetric
neighborhood $U$ of $e$ acting uniformly equicontinuously.
For $g_0=e$ the proof of Proposition~\ref{p:techn} uses (a) only at
$e$, and (b) holds by Remark~\ref{r:2lcs}(1). Hence $\tilde z$ is
continuous at $e$. For any $g_0\in G$ the vector $g_0z$ is also
weakly continuous since $g\mapsto gg_0$ is continuous. Applying the
same argument to $g_0z$ at $e$ gives continuity of $\tilde z$ at $g_0$.

\end{remark}

\begin{thm}\label{t:local-wap-strong}
	Let $E$ be a l.c.s., $G$ a left topological group and
	$h\colon G\to\GL(E)$ a weakly continuous homomorphism.
	Assume that $h(U^{-1})$ is equicontinuous for some neighborhood
	$U$ of $e$ in $G$. If every vector $z\in E$ is {\it locally wap},
	i.e., for some neighborhood $V$ of $e$ (depending on $z$) the set
	$Vz$ is relatively weakly compact in $E$, then $h$ is strongly continuous.
\end{thm}
\begin{proof}
	For each $g\in G$, $gU$ is a neighborhood of $g$ and the family
	$h((gU)^{-1})=h(U^{-1})h(g^{-1})$ is equicontinuous, hence
	uniformly equicontinuous by linearity. This gives condition (a)
	of Proposition~\ref{p:techn}. For each $z\in E$ choose $V$ as
	above. The weak closure of $Vz$ is weakly compact. Hence $Vz$ is
	fragmented by Lemmas~\ref{l:fr} and~\ref{simple-fr}(3), giving (b).
	By weak continuity of $h$ we have (c). The assertion follows
	from Proposition~\ref{p:techn}.
\end{proof}

For the case of wap representations see
\cite[Remark~2.6(1)]{Me-OperTop01} and the reference there to
Troallic \cite[Corollary~5.3]{Tr}.

Recall that $\Is_w(V)$ is a semitopological group for every normed
space $V$ (Exercise~\ref{exer-Theta-w}(2)).

\begin{question} \label{q:WOT-isometry-group}\openquestionindex{q:WOT-isometry-group}{continuity of the group operations on $\Is_w(V)$}
	For which Banach spaces $V$ is $\Is_w(V)$ a topological group?
\end{question}

This holds whenever $\Is(V)$ is light, since $\Is(V)$ is a topological
group in the strong operator topology (Exercise~\ref{exer-Theta-w}(1)).
In particular, it holds for every Banach space $V$ with PCP, e.g.,
for every reflexive $V$ (Corollary~\ref{c:w=s}).
For Asplund spaces see
Corollary~\ref{c:WOT-Asplund} below. This includes the space $c$
of convergent real sequences, although $\Is(c)$ is not light
\cite[Proposition~4.3]{AFGR}.

\begin{samepage}
For the Cantor space $K=\{0,1\}\times\{0,1\}^{\N}$ inversion at $I$
and multiplication at $(I,I)$ in $\Is_w(C(K))$ are discontinuous
(cf.~\cite[Corollary~5.6]{AFGR} for the failure of lightness).
Let $\tau_n$ flip the $n$-th coordinate of $x\in\{0,1\}^{\N}$ and put
$D_n=\{x:x_n=1,\ x_j=0\ \text{for }j<n\}$.
With addition modulo $2$ in the first coordinate define
\[
h_n(b,x)=(b+\mathbf1_{D_n}(x),\tau_n x).
\]
These are homeomorphisms, with
$h_n^{-1}(b,x)=(b+\mathbf1_{D_n}(\tau_n x),\tau_n x)$.
The clopen sets $D_n$ are pairwise disjoint, so $h_n$ converges
pointwise to the identity. By bounded convergence the isometries
$T_nf=f\circ h_n$ converge to $I$ in WOT.
But for $p=(0,\mathbf0)$ we have
$h_n^{-1}(p)=(1,e_n)$ and $h_n^2(p)=(1,\mathbf0)$,
where $e_n=\tau_n\mathbf0$. Thus for $f(b,x)=b$,
\[
(T_n^{-1}f)(p)=(T_n^2f)(p)=1,\qquad f(p)=0.
\]
Hence even squaring is discontinuous at $I$.\par
\end{samepage}

\sk
\section{Dual actions: continuity and discontinuity}\label{s:dual-continuity}

\begin{defin} \label{d:dual}
	Let $\pi\colon G\times V\to V$ be a jointly continuous left
	action of a topological group $G$ on a Banach space $V$ by
	linear operators. The \emph{adjoint (dual) right action} on $V^*$
	is defined by $(\psi g)(v):=\psi(gv)$. The corresponding
	\emph{adjoint (dual) left action} is
	\[
	 \pi^*\colon G\times V^*\to V^*,\qquad
	 (g\psi)(v):=\psi(g^{-1}v).
	\]
\end{defin}

If $h\colon G\to\GL(V)$ is the corresponding homomorphism, then
$\psi g=h(g)^*\psi$ and $g\psi=h(g^{-1})^*\psi$. Since inversion
in $G$ is continuous, joint continuity of either dual action implies
that of the other. A natural question is whether $\pi^*$ is jointly
continuous for the norm topology on $V^*$. When this is the case
we say that $\pi$ (or $h$) is \emph{adjoint continuous}%
\index{representation!adjoint continuous}.

Recall also the convention of Definition~\ref{d:repr}. For a right
action $vs=h(s)v$ of a monoid $S$ on $V$ by bounded linear operators,
the co-homomorphism $h$
induces directly the left action on $V^*$ given by
\[
 (s\psi)(v)=\psi(vs),\qquad s\psi=h(s)^*\psi.
\]
Indeed, $h(st)^*=h(s)^*h(t)^*$. This formula applies in particular
to co-representations of semitopological groups, independently of
the continuity of inversion.

Even continuous actions by linear isometries need not be adjoint
continuous.

\begin{ex} \label{ex:dualact}  \
	\begin{enumerate}
		\item Let $V=l_1$ and let $S(\N)$ be the subgroup of $\Is(V)_s$
		consisting of all permutations of the coordinates
		(cf.~\cite[Remark~2.3]{Me-OperTop01}). The dual action on
		$l_1^*=l_\infty$ is discontinuous. Indeed, take
		$\psi\in l_\infty$ with $\psi_{2n-1}=0$ and $\psi_{2n}=1$ for every $n\in\N$. Then
		for every neighborhood $O$ of the identity in $S(\N)$ we have
		\[
		 \sup\{\|g\psi-\psi\|:g\in O\}=1.
		\]
		The strong operator topology on $S(\N)$ is the topology of
		pointwise convergence on the discrete space $\N$. To see this,
		test on the unit vectors and, conversely, use the density of
		the finitely supported vectors and the isometry property.
		Thus $O$ contains the pointwise stabilizer of a finite set.
		Interchanging an odd and an even integer outside this set gives
		the required equality.
		\item For the circle group $G=\T$ consider the regular action
		on $C(\T)$ given by $(gf)(t)=f(g^{-1}t)$. It is jointly
		continuous by uniform continuity of each $f$ and the isometry
		property. But $g\delta_e=\delta_g$ and
		$\|\delta_g-\delta_e\|=2$ for every $g\ne e$.
	\end{enumerate}
\end{ex}

Denote by $T_s$ the strong operator topology on $L(V)$ and by
$T_{s^*}$ the topology of pointwise norm convergence of the adjoints
(cf.~\cite[\S2]{Me-OperTop01}). Thus $T_i\to T$ in $T_{s^*}$ iff
$\|T_i^*\psi-T^*\psi\|\to0$ for every $\psi\in V^*$. Since inversion
is continuous on $\Is(V)_s$ (Exercise~\ref{exer-Theta-w}(1)),
Example~\ref{ex:dualact} shows that in general
\[
 T_{s^*}\bigm|_{\Is(V)}\not\subseteq T_s\bigm|_{\Is(V)}.
\]
In particular, these two topologies need not coincide.

\begin{samepage}
\begin{thm} \cite[Corollary~6.9]{Me-FragmCont98}
	Let $V$ be an Asplund Banach space,\label{t:dual} $G$ a topological group
	and $\pi\colon G\times V\to V$ a jointly continuous linear action.
	Then the dual action
	\[
	 \pi^*\colon G\times V^*\to V^*,\qquad (gm)(v):=m(g^{-1}v)
	\]
	is jointly continuous for the norm topology on $V^*$.
\end{thm}
\end{samepage}
\begin{proof}
	Write $A_gv=gv$ and $B_gm=gm$, so that $B_g=A_{g^{-1}}^*$.
	By Proposition~\ref{p:ActBanach} the family $A_g$ is locally
	norm bounded. Since inversion in $G$ is continuous, the family
	$B_g$ is locally norm bounded as well.

	Fix $z\in V^*$. We apply Proposition~\ref{p:techn} to $X=V^*$
	with the weak-star topology $\tau$ and the norm uniformity $\U$.
	For every $g_0\in G$ choose a neighborhood $U$ of $g_0$ such that
	\[
	 \sup_{g\in U}\|B_{g^{-1}}\|=\sup_{g\in U}\|A_g\|<\infty.
	\]
	Thus $U^{-1}$ acts uniformly equicontinuously, giving (a).
	For some neighborhood $W$ of $e$ the set $Wz$ is
	bounded, hence $(w^*,\mathrm{norm})$-fragmented by
	Fact~\ref{f:Asp}(3). This gives (b). For each $v\in V$ the map
	$g\mapsto (gz)(v)=z(g^{-1}v)$ is continuous by continuity of
	inversion and of the original orbit maps. This gives (c).
	Hence $g\mapsto gz$ is norm continuous.

	Finally, for $g$ near $g_0$ we have $\|B_g\|\leq M$ for some $M$.
	Thus
	\[
	 \|gm-g_0z\|\leq M\|m-z\|+\|gz-g_0z\|,
	\]
	which proves joint continuity (see also Exercise~\ref{l:q-cont}).
\end{proof}

Separate continuity of the original action in Theorem~\ref{t:dual}
does not suffice. Let the additive group $G=(l_2,w)$ act on the
Hilbert space $l_2\oplus_2\R$ by
\[
 A_a(x,t)=(x,t+\langle a,x\rangle).
\]
This action is separately continuous. Identifying the space with
its dual, we have $A_{-a}^*(0,1)=(-a,1)$. Thus even this dual orbit
map fails to be norm continuous, since $e_n\to0$ weakly in $l_2$.

\begin{thm} \label{kadec} \cite[Theorem~8.1]{Me-FRepres03}
	Let $G\leq\GL(V)$ be a bounded subgroup and $X$ a bounded,
	(weak, norm)-fragmented $G$-invariant subset of a Banach space $V$.
	Then every $G$-invariant subset $Y$ of $X$ for which $(Y,w)$
	is quasiminimal is a light subset of $V$. In particular, every
	orbit in $X$ is light. We do not require $Y$ to be closed.
\end{thm}
\begin{proof}
	The translations are weakly continuous and
	$\|gx-gy\|\leq M\|x-y\|$ for $M=\sup_{g\in G}\|g\|$.
	Apply Proposition~\ref{p:techn0}(2) with the weak topology and
	the norm uniformity on $X$.
\end{proof}

\begin{thm} \label{t:old}
	\cite[Theorem~2.8]{Me-OperTop01},
	\cite[Corollaries~8.2 and~8.3]{Me-FRepres03}
	Let $V$ be a Banach space with PCP (e.g., a reflexive space,
	a space with RNP or the dual of an Asplund space).
	\begin{enumerate}
		\item For every bounded subgroup $G\leq\GL(V)$ and every
		$v\in V$ the orbit $Gv$ is a light subset of $V$.
		\item Every bounded subgroup $G\leq\GL(V)$ is light.
		\item Let $H$ be a group endowed with a topology. Every weakly
		continuous homomorphism or co-homomorphism $h\colon H\to\GL(V)$
		with bounded image is strongly continuous.
	\end{enumerate}
\end{thm}
\begin{proof}
	(1) By Theorem~\ref{f:BanPCP}, the bounded set $Gv$ is
	(weak, norm)-fragmented. Apply Theorem~\ref{kadec} to $Gv$.

	(2) For every $v\in V$ the orbit map $g\mapsto gv$ is continuous
	from $G$ with the weak operator topology to $(Gv,w)$, hence by
	(1) also to $Gv$ with its norm topology.

	(3) Apply (2) to the subgroup $h(H)$.
\end{proof}

\begin{cor} \label{c:w=s}
The weak and strong operator topologies coincide on $\Is(V)$ for
every Banach space $V$ with PCP (e.g., for reflexive $V$).
\end{cor}
\begin{proof}
	Apply Theorem~\ref{t:old}(2) to the bounded subgroup $\Is(V)$.
\end{proof}

\begin{remark} \label{r:NotLight}
	For $V=C([0,1]^2)$ the group $\Is(V)$ is not light
	\cite[Remark~2.9(3)]{Me-OperTop01},
	\cite[Theorem~5.9(b)]{AFGR}. Indeed, choose continuous functions
	$u_n\colon[0,1]\to[0,1]$ of norm one with pairwise disjoint
	supports. The homeomorphisms
	\[
	 h_n(x,y)=\big((1-u_n(y))x+u_n(y)x^2,y\big)
	\]
	converge pointwise to the identity. Thus $T_nf=f\circ h_n$
	converges weakly to $f$ for every $f\in V$ by bounded convergence.
	But for $f(x,y)=x$ we have $\|T_nf-f\|=1/4$ for every $n$.
\end{remark}

Some boundedness condition is necessary even for $l_2$
\cite[Remark~2.9(1)]{Me-OperTop01}. Indeed, $\GL(l_2)$ is not light.
For $n\geq2$ put
\[
 T_nx=x+\langle x,e_1\rangle e_n.
\]
Then $T_n^{-1}x=x-\langle x,e_1\rangle e_n$ and $T_n\to I$ in WOT,
whereas $\|T_ne_1-e_1\|=1$.

The assertion about operator topologies in Theorem~\ref{t:old}(2)
can fail for bounded semigroups. For example, $\frac12 T_n\to\frac12 I$
in WOT but not in SOT, in the semigroup $\Theta(l_2)\cap\GL(l_2)$, since
$\|T_n\|\leq2$. Moreover, $\Theta(l_2)$ is WOT-compact by Lemma~\ref{l:refl}
but is not SOT-compact (cf.~\cite[Remark~2.9(2)]{Me-OperTop01}).
Indeed, the contractions $x\mapsto\langle x,e_1\rangle e_n$ send
$e_1$ to $e_n$, and the latter sequence has no norm-convergent subnet.

For a locally uniformly bounded representation of a topological group
$G$ on a Banach space with PCP, weak continuity implies strong continuity
(Shtern \cite[Theorem~1]{Sh-ws}). Indeed, choose a symmetric neighborhood
$U$ of $e$ on which the representation is norm bounded. For every
$g\in G$ the operators corresponding to $(gU)^{-1}=U g^{-1}$ are
uniformly bounded and each $Uz$ is fragmented by Theorem~\ref{f:BanPCP}.
Now apply Proposition~\ref{p:techn} to each vector $z$.

\sk

\begin{prop} \label{chech} \cite[Proposition~8.4]{Me-FRepres03}
	Let a semitopological group $G$ act separately continuously on $X$
	and let $f\in C(X)$. Suppose that $({\cls}_w(fG),w)$ is a Namioka
	space. Then $fG$ is light in $C(X)$.
\end{prop}
\begin{proof}
Put $E=C(X)$ and $K={\cls}_w(fG)$. As in the proof of
Proposition~\ref{p:Namioka-light}, apply the Namioka property to
evaluation on $(K,w)\times(B_{E^*},w^*)$. By compactness of the
second factor there is a point $u_0\in K$ at which the identity
map $(K,w)\to(K,\|\cdot\|)$ is continuous.
	Given $\eps>0$, choose a relatively weakly open neighborhood
	$W$ of $u_0$ in $K$ of norm diameter less than $\eps$.
	By density, $fg_0\in W$ for some $g_0\in G$.
	Each right translation on $E$ is a linear isometry onto $E$ and
	restricts to a weak homeomorphism of $K$. Hence for every $h\in G$
	the set $Wg_0^{-1}h$ is a relatively weakly open neighborhood of
	$fh$ in $K$ of the same norm diameter. This proves the assertion.
\end{proof}

\begin{thm} \label{c-waplight} (cf.~\cite[Theorem~8.5]{Me-FRepres03})
	Let a semitopological group $G$ act separately continuously on $X$.
	Then for every $f\in\WAP(X)$ the pointwise and norm
	topologies coincide on the orbit $fG$. For every $f\in\WAP(G)$
	these topologies coincide on each of the orbits $fG$ and $Gf$.
	In particular, $\WAP(X)\subseteq\RUC(X)$ and
	$\WAP(G)\subseteq\RUC(G)\cap\LUC(G)$.
\end{thm}
\begin{proof}
	By Definition~\ref{d:WAP}(1), $K={\cls}_w(fG)$ is weakly compact,
	hence a Namioka space in its weak topology. By Proposition~\ref{chech}
	the orbit $fG$ is light. On $K$ the weak and pointwise topologies
	coincide by compactness. Thus the pointwise and norm topologies
	coincide on $fG$. Since $g\mapsto fg$ is pointwise continuous by
	separate continuity of the action, it is norm continuous.
	Hence $f\in\RUC(X)$.

	For $f\in\WAP(G)$, the symmetry of the double limit property of
	$(s,t)\mapsto f(st)$ gives $f\in\WAP(G^{op})$
	\cite[Proposition~7]{Groth52}. Applying the first assertion to
	$G^{op}$ gives the assertion for $Gf$ and shows that
	$f\in\LUC(G)$.
\end{proof}

\sk
We now turn to weak-star lightness (Definition~\ref{d:light}(2)).
On $G\leq\GL(V)$ denote by $\mathord{*}\mathrm{WOT}$ and
$\mathord{*}\mathrm{SOT}$ the topologies of pointwise weak-star
and pointwise norm convergence of the adjoints $T^*$ on $V^*$,
respectively. Thus $\mathord{*}\mathrm{SOT}=T_{s^*}|_G$ in the
notation following Example~\ref{ex:dualact}. Since
$(T^*\psi)(v)=\psi(Tv)$, we have
\[
\mathrm{WOT}=\mathord{*}\mathrm{WOT}\subseteq
\mathrm{SOT}\cap\mathord{*}\mathrm{SOT}.
\]

Here the equality concerns topologies on $G\leq\GL(V)$. On
$\GL(V^*)$ the ordinary weak operator topology tests the vectors
of $V^*$ against all of $V^{**}$, whereas the weak-star operator
topology uses only $V$. These topologies may differ even on a
group of isometries. For example, let $V=l_1$ and let $D_n$ on $l_\infty$
leave the first $n$ coordinates unchanged and change the signs of
all the remaining coordinates. Then $D_n\psi\to\psi$ weak-star for
every $\psi\in l_\infty$, since
$|\langle v,D_n\psi-\psi\rangle|\leq 2\|\psi\|\sum_{k>n}|v_k|$
for every $v\in l_1$. But if $F\in(l_\infty)^*$ extends the limit
functional on $c$, then $F(D_n\mathbf1)=-1$ and $F(\mathbf1)=1$.
Thus $D_n$ does not converge to $I$ in the ordinary WOT on $\Is(l_\infty)$.

Observe also that $T^*\psi=\psi T$ corresponds to the right dual
action of Definition~\ref{d:dual}. Using the left dual action
$T\psi=(T^{-1})^*\psi$ instead would give, for pointwise weak-star
convergence, the condition $T_i^{-1}\to T^{-1}$ in WOT. Inversion
need not be WOT-continuous, even on $\Is(V)$, as the Cantor space
example at the end of Section~\ref{s:light} shows.

Every norm bounded subgroup $G\leq\GL(V)$ is a topological group in
SOT. Indeed, let $M=\sup_{T\in G}\|T\|$. For $T_i\to T$ in SOT and
$v_i\to v$ in norm we have
\[
 \|T_iv_i-Tv\|\leq M\|v_i-v\|+\|(T_i-T)v\|.
\]
This proves joint continuity of the action on $V$ and, taking
$v_i=R_i x$ and $v=Rx$ with $R_i\to R$ in SOT, also of multiplication
on $G$. Continuity of inversion follows from
\[
 \|T_i^{-1}v-T^{-1}v\|\leq M\|(T-T_i)T^{-1}v\|.
\]
If $V$ is Asplund, Theorem~\ref{t:dual} gives norm continuity of
$T\mapsto(T^{-1})^*\psi$ on $G$ with SOT. Composing with inversion
we obtain norm continuity of $T\mapsto T^*\psi$. Hence
$\mathord{*}\mathrm{SOT}\subseteq\mathrm{SOT}$ on $G$. In fact, we have
the following stronger assertion.

\begin{thm} \label{t:NP} \cite[Theorem~8.6]{Me-FRepres03}
	Suppose that $V$ is an Asplund Banach space, $G\leq\GL(V)$ is a
	bounded subgroup and $X\subset V^*$ is a bounded $G$-invariant subset.
	\bit
	\item[(i)] If $(X,w^*)$ is quasiminimal (e.g., a one-orbit system),
	then $X$ is weak-star light.
	\item[(ii)] The weak-star and strong-star operator topologies
	coincide on $G$ (e.g., on $\Is(V)$). Hence on $G$ we have
	\[
	 \mathrm{WOT}=\mathord{*}\mathrm{WOT}=\mathord{*}\mathrm{SOT}\subseteq\mathrm{SOT}.
	\]
	\eit
\end{thm}
\begin{proof}
	(i) The operators $T^*$, $T\in G$, form a bounded group of
	weak-star continuous operators on $V^*$. They act uniformly
	equicontinuously for the norm uniformity. Since $X$ is
	$(w^*,\mathrm{norm})$-fragmented by Fact~\ref{f:Asp}(3), we may
	apply Proposition~\ref{p:techn0}(2).

	(ii) For each $\psi\in V^*$ the set $\{T^*\psi:T\in G\}$ is a
	bounded orbit, hence weak-star light by (i). Therefore the two
	topologies induced on $G$ by the adjoint maps coincide.
\end{proof}

\begin{cor}\label{c:WOT-Asplund}
Let $V$ be an Asplund Banach space. Every norm bounded subgroup
$G\leq\GL(V)$ is a topological group in the weak operator topology.
\end{cor}
\begin{proof}
By Theorem~\ref{t:NP}(ii), $T\mapsto T^*$ is a topological
anti-isomorphism of $(G,\mathrm{WOT})$ onto $\{T^*:T\in G\}$
with the strong operator topology. The latter is a norm bounded
subgroup of $\GL(V^*)$, hence a topological group by the observation
preceding Theorem~\ref{t:NP}.
\end{proof}

In particular, for every scattered compact space $K$ the group
$\Is_w(C(K))$ is a topological group (Corollary~\ref{c:scattered}).
If $K$ is infinite, $\Is(C(K))$ is not light
\cite[Theorem~5.5]{AFGR}. Indeed, the isolated points of $K$ are
dense. Choose distinct isolated points $x_n$ and put
$T_nf=(1-2\mathbf1_{\{x_n\}})f$. Then $T_n\to I$ in WOT by bounded
convergence, while $\|T_n\mathbf1-\mathbf1\|=2$.
Compare Question~\ref{q:WOT-isometry-group}.

For topological groups the inclusion
$\WAP(G)\subseteq\LUC(G)\cap\RUC(G)$ is well known (see D.~Helmer
\cite{Helmer80}). For semitopological groups we have the following result.

\begin{thm} \label{forasplf} (Generalized Helmer's theorem)
\cite[Proposition~8.9 and Corollary~8.10]{Me-FRepres03}
For every semitopological group $G$ we have
\[
\WAP(G)\subseteq\Asp(G)\subseteq\LUC(G)\cap\RUC(G),\qquad
\Asp_{s.c}(G)\subseteq\LUC(G).
\]
\end{thm}
\begin{proof}
By Theorem~\ref{c-waplight}, $\WAP(G)\subseteq\RUC(G)$.
Hence every WAP function on $G$ is a coefficient of a strongly
continuous reflexive co-representation by Theorem~\ref{t:matTame}(ii).
Since reflexive spaces are Asplund, this gives the first inclusion.

For $f\in\Asp_{s.c}(G)$ write $f=m_{v,\psi}$ using a weakly continuous
co-representation $h$ on an Asplund space $V$
(Theorem~\ref{t:matTame}(i)). Here $h(G)\leq\Is(V)$ and
$g\psi=h(g)^*\psi$. Thus $g\mapsto g\psi$ is weak-star continuous
since $(g\psi)(u)=\psi(h(g)u)$ for every $u\in V$. By
Theorem~\ref{t:NP}(i) the orbit $G\psi$ is weak-star light, so
this map is norm continuous. Hence $f\in\LUC(G)$ by
Lemma~\ref{introversion}(3) (see also
\cite[Proposition~8.9]{Me-FRepres03}). If $f\in\Asp(G)$ we can
take the co-representation strongly continuous, so also
$f\in\RUC(G)$. The example on p.~\pageref{ex:Asp-sc-group} shows
that $\Asp_{s.c}(G)$ need not be contained in $\RUC(G)$.
\end{proof}

Theorem~\ref{t:NP} holds more generally for Namioka--Phelps spaces
(Definition~\ref{NP}), with $G$ and $X$ equicontinuous and with
the strong dual uniformity $\xi^*$ in place of the norm uniformity
\cite[Theorem~8.6]{Me-FRepres03}. Indeed, for every bounded subset
$B$ of $V$ the set $GB$ is bounded. Thus
\[
 \sup_{T\in G}\sup_{v\in B}|(T^*\psi)(v)|
 =\sup_{u\in GB}|\psi(u)|,
\]
which gives uniform equicontinuity of the adjoints for $\xi^*$.
Moreover, each orbit in $V^*$ is equicontinuous by equicontinuity
of $G$. The same proof now applies.

\sk
We next recall a version of Lawson's theorem and give a geometric
proof using representations of dynamical systems on reflexive spaces,
following \cite[Fact~2.8 and p.~539]{Me-FRepres03}.

\begin{thm} \label{f:Lawson}
	\emph{(Ellis--Lawson Joint Continuity Theorem)}%
	\index{Theorem!Ellis-Lawson}
	\cite[Corollary~5.2, Proposition~6.2 and Corollary~6.3]{La74}
	Let $G$ be a subgroup of a compact semitopological monoid $S$,
	with the relative topology. Suppose that $S\times X\to X$ is
	a separately continuous action on a compact space $X$. Then
	the restricted map $G\times X\to X$ is jointly continuous and
	$G$ is a topological group.
\end{thm}
\begin{proof}
	The identity $p$ of $G$ need not be the identity of $S$.
	Put $P=\overline G$ in $S$. By separate continuity of
	multiplication, $gP\subseteq P$ for each $g\in G$, hence
	$PP\subseteq P$. Also $ps=sp=s$ for every $s\in P$, by density.
	Thus $P$ is a compact semitopological monoid with identity $p$.

	Put $Y=pX$. Then $Y$ is compact and $P$-invariant, since
	$p(sy)=sy$ for $s\in P$ and $y\in Y$. The restricted action
	on $Y$ is separately continuous and unital, as $p^2=p$. For
	$g\in G$ we have $gx=g(px)$. Since $x\mapsto px$ is continuous,
	it suffices to prove joint continuity on $G\times Y$.

	For each $f\in C(Y)$ the map $P\to C(Y)$, $s\mapsto fs$, is
	continuous for the pointwise topology. Thus $fP$ is pointwise
	compact and norm
	bounded, hence weakly compact by Grothendieck's theorem
	(Fact~\ref{f:GrothDLP}(2)). It follows that $(P,Y)$ is WAP.

	By Theorem~\ref{t:Bomba}(1) there is a family of weakly continuous
	representations $(h_i,\a_i)$ of $(P,Y)$ on reflexive Banach
	spaces $V_i$ such that the maps $\a_i$ separate the points of $Y$.
	Rescaling the bounded maps $\a_i$ if necessary, we have
	\[
	 h_i\colon P\to\Theta(V_i),\qquad
	 \a_i\colon Y\to (B_{V_i^*},w^*),\qquad
	 \a_i(sy)=h_i(s)^*\a_i(y).
	\]
	By Definition~\ref{d:repr} each co-homomorphism $h_i$ is unital,
	so $h_i(p)=I_{V_i}$.
	Thus $h_i(g)$ and $h_i(g^{-1})$ are mutually inverse contractions
	for $g\in G$. In particular, $h_i(G)\subseteq\Is(V_i)$.

By Corollary~\ref{c:w=s}, WOT and SOT coincide on $\Is(V_i)$.
	Hence $h_i|_G$ is strongly continuous. By Lemma~\ref{l:opp}
	the map
	\[
	 G\times(B_{V_i^*},w^*)\to(B_{V_i^*},w^*),\qquad
	 (g,\psi)\mapsto h_i(g)^*\psi
	\]
	is jointly continuous. It follows that $(g,y)\mapsto\a_i(gy)$
	is continuous for every $i$. Since $Y$ is compact, the diagonal
	map $y\mapsto(\a_i(y))_i$ is a topological embedding. This proves
	joint continuity on $G\times Y$ and hence on $G\times X$.

	Finally, take $X=S$ with the multiplication action. We obtain
	joint continuity of multiplication on $G\times S$, in particular
	on $G\times G$. Let $g_j\to g$ in $G$. If a subnet of
	$(g_j^{-1})$ converges in $P$ to $q$, then $gq=p$ by joint
	continuity on $G\times P$. As $p$ is the identity of $P$,
	this gives $q=g^{-1}$. By compactness of $P$ it follows that
	$g_j^{-1}\to g^{-1}$. Thus inversion on $G$ is continuous.
\end{proof}

As a corollary we obtain the classical result of R.~Ellis \cite{EllisThm}.

\begin{thm} \label{t:Ellis} \index{Theorem!Ellis}
	\emph{(Ellis' Theorem)} Every compact semitopological group is a
	topological group.
\end{thm}
\begin{proof}
	Take $S=G$ with its multiplication action on $X=G$ in
	Theorem~\ref{f:Lawson}.
\end{proof}

See also \cite[Theorem~2.2]{MPU01} and the generalization of
Theorem~\ref{t:Ellis} in Theorem~\ref{gen-Ellis} below.

\subsection*{Exercises}

\begin{exer}\label{ex:Asp-step-means}
Return to the system of Exercise~\ref{ex:HNS-step}.
Show that $f=\mathbf1_{\{n\in\Z:n\geq0\}}$ belongs to $\Asp(\Z)$
and that for every $a\in[0,1]$ there is an invariant mean $m_a$
on $\Asp(\Z)$ with $m_a(f)=a$. Compare Remark~\ref{remarks}(1).
\end{exer}

\begin{exer}\label{ex:dual-cont-vectors}
For the permutation representation of $S(\N)$ on $l_1$ in
Example~\ref{ex:dualact}(1), show that the norm continuous vectors
of the dual action on $l_\infty$ form precisely the space $c$
of convergent sequences.
\end{exer}

\begin{exer}\label{ex:sign-topologies}
Let $G$ be the group of sequences of signs $(\eps_n)$ with
$\eps_n=1$ for all but finitely many $n$. Let $G$ act by coordinatewise
multiplication on $c$ and on $l_1$. Determine the weak, strong and
strong-star operator topologies on $G$ in both cases.
\end{exer}

\section*{Notes to Chapter~\thechapter}

The fixed point theorem of C.~Ryll-Nardzewski \cite{Ryll} stimulated
several geometric and dynamical approaches to fixed point theory.
Among them we mention the work of I.~Namioka and E.~Asplund
\cite{N-A}, I.~Namioka \cite{Na-Isr,Na72,Na-affine}, E.~Glasner
\cite{Gl-comp,Gl-book}, W.A.~Veech \cite{Veech} and G.~Hansel
and J.P.~Troallic \cite{Ha-Tr}. See also \cite{BJM,Gra-Dug}.

An important step in the proofs of Namioka and Veech is to lift
distality from the original topology to the weak topology on a
suitable minimal subsystem. One can then apply H.~Furstenberg's
theorem on invariant measures for distal systems. Furstenberg
\cite{Furst63} proved the structure theorem for minimal distal
metric $G$-systems. R.~Ellis \cite{Ellis-P} extended it to
arbitrary compact minimal distal $G$-systems.

In our joint work with E.~Glasner \cite{GM-fixp12} we used
nonsensitivity in the lifting argument. This led to the fixed point
property for dual systems of Namioka--Phelps spaces and to the left
amenability of $\Asp(G)$. The example of E.~Glasner and B.~Weiss
\cite{GW2} of a transitive locally equicontinuous system with
uncountably many minimal subsets gives rise to as many invariant
means on $\Asp(\Z)$ (Remark~\ref{remarks}(1)).

My original motivation for introducing Namioka--Phelps spaces
\cite{Me-FragmCont98} came from the problem of continuity of dual
actions. The same fragmentability properties proved useful in studying
weakly continuous representations and light groups of operators
\cite{Me-OperTop01,Me-FRepres03}. For the connection with invariant
renormings see L.~Antunes, V.~Ferenczi, S.~Grivaux and C.~Rosendal
\cite{AFGR}.

For locally compact groups K.~de Leeuw and I.~Glicksberg~\cite{LG2}
attributed their proof of the Banach space case of
Theorem~\ref{t:LCweak-strong} to Mirkil. B.E.~Johnson~\cite{Johnson72}
gave a detailed proof. For the history of this result and comments on
the proof in~\cite{Lyubich} see A.I.~Shtern~\cite[p.~500, footnote~6]{Sh-AP05}.
See also~\cite{Sh-ws}.

For joint continuity of semigroup actions see I.~Namioka~\cite{Na-jct},
G.~Hansel and J.P.~Troallic~\cite{HT}, J.D.~Lawson~\cite{La74,La-additional,La-points}
and D.~Helmer~\cite{Helmer80,Helmer81}.

In our joint paper with V.G.~Pestov and V.V.~Uspenskij
\cite[Theorem~2.2]{MPU01} we gave a short proof of the Ellis--Lawson
theorem for the translation action of the group of invertible elements
of a compact semitopological monoid. We used reflexive representations
and the coincidence of the weak and strong operator topologies on the
isometry group of a reflexive space. Theorem~\ref{f:Lawson} presents
this approach for actions on arbitrary compact spaces.
\chapter{Strongly uniformly continuous functions and  systems} \label{s:SUC}

In this chapter we present some results from \cite{GM-NewAlg08} and
answer a question raised there. For a topological group $G$ we
consider the algebra $\SUC(G)$ of \emph{strongly uniformly continuous}
functions. We have
\[
 \WAP(G)\subseteq\Asp(G)\subseteq LE(G)\subseteq\SUC(G)\subseteq\UC(G)
\]
(see Theorems~\ref{forasplf} and~\ref{l:inclusions}(2)).

Recall from Section~\ref{s:p-univ} that a closed unital left
translation invariant subalgebra $\Acal$ of $\RUC(G)$ is
\emph{point-universal} iff the associated $G$-compactification
$G\to G^{\Acal}$ is a right topological semigroup compactification,
or, equivalently, iff $\Acal$ is left m-introverted
(Definition~\ref{def-day} and Lemma~\ref{l:pu}).
The algebra $\SUC(G)$ is the largest point-universal $G$-subalgebra
of $\UC(G)$ (Lemma~\ref{p:qLE} and Theorem~\ref{t:SUC}(b)).

As we mentioned in Remark~\ref{r:ex}, every WAP function on the Polish
group $G=H_+[0,1]$ of orientation-preserving homeomorphisms of the
unit interval is constant \cite[Main Theorem~3.1]{Me-Rup01}.
In Theorem~\ref{interval} we show that $G$ is even SUC-trivial.
Here we use Uspenskij's geometric description of the Roelcke
compactification $G^{\UC}$ (see \cite{U01} and
\cite[Example~4.4]{Usp-comp}). Using results of Uspenskij
\cite{Usp-sub,Usp-comp}, Pestov \cite[Corollary~1.4]{Pe-new} deduced
the reflexive triviality of the isometry group $\Is(\U_1)$ of the
Urysohn sphere. A similar argument gives the SUC-triviality of
$\Is(\U_1)$ (Theorem~\ref{t:conclusions}(1), see also
\cite[Theorems~8.3 and~10.3(1)]{GM-NewAlg08}).

For the symmetric group $G=S(\N)$ with the topology of pointwise
convergence, $\WAP(G)=\UC(G)$ by \cite[Theorem~12.2(1)]{GM-NewAlg08}.
Hence $\WAP(G)=\SUC(G)=\UC(G)$. The same equalities hold for the
unitary group $U(H)$ of an infinite-dimensional separable complex
Hilbert space $H$ with the strong operator topology
(Example~\ref{e:unit}). We will return to the symmetric group
in Example~\ref{e:adj-product}, this time with a strictly finer
topology. For the homeomorphism group $G=H(C)$ of
the Cantor set, $\SUC(G)\subsetneqq\UC(G)$
\cite[Theorem~13.4]{GM-NewAlg08}. Hence its Roelcke compactification
is not a right topological semigroup compactification
(Corollary~\ref{p:CUSUC}).

In Section~\ref{s:mat-SUC} we distinguish the space $m_{\adj}(G)$ of
all matrix coefficients of adjoint continuous co-representations
from the closed algebra ${\adj}(G)$ generated by them (Definition~\ref{d:adj}
and Proposition~\ref{p:adj-algebra}). We characterize the individual
coefficients in terms of left introversion and the cyclic affine
compactification $Q_f$ (Theorem~\ref{t:adj-coeff}).
By Theorem~\ref{t:LE-adj} and Corollary~\ref{c:adjisSUC},
\[
 LE(G)\subseteq m_{\adj}(G)\subseteq{\adj}(G)\subseteq\SUC(G).
\]
If $G$ is a $k$-space or a SIN group, then every SUC function
is a single such coefficient (Corollary~\ref{c:adj-SIN}). On the other
hand, all three inclusions can be proper for the same group
(Theorem~\ref{t:adj-proper-SUC}). Theorem~\ref{q:adj=suc}
summarizes the answers to \cite[Question~9.14]{GM-NewAlg08}.

In Section~\ref{s:minimal-groups} we present an application of
SUC-small sets and Banach representations to the construction of
minimal topological groups, proving that every Hausdorff topological
group is a group retract of a minimal topological group
\cite{Me-allmin08}.

\section{Basic facts about SUC} \label{s:SUC-basic}

Throughout this chapter $G$ denotes a topological group. Unless
otherwise stated, the actions on $G$-spaces and on compact
$G$-systems are jointly continuous. Denote by $\mathcal{L}$ and
$\mathcal{R}$ the left and right uniformities on $G$, respectively.
We start with a simple observation.

\begin{lem} \label{l:right}
	For every compact $G$-space $X$
	with a continuous action, the
	orbit map
	$$
	\widetilde{x}: (G, \mathcal{R}) \to (X,\mu_X), \ \ \ g \mapsto gx
	$$
	is uniformly
	continuous for every $x \in X$.
\end{lem}
\begin{proof}
	Let $\eps\in\mu_X$. Joint continuity at the points of $\{e\}\times X$
	and compactness of $X$ give a \nbd $U$ of $e$ such that
	$(uy,y)\in\eps$ for every $u\in U$ and $y\in X$. In particular,
	$(ugx,gx)\in\eps$ for every $g\in G$, $u\in U$ and $x\in X$.
	Thus the same $U$ works for all the orbit maps.
\end{proof}

In general one cannot replace $\mathcal{R}$ by $\mathcal{L}$.
For example, let $G=S(\N)$ with the topology of pointwise convergence
act on $X=\{0,1\}^{\N}$ by $(gx)(i)=x(g^{-1}i)$. Take an $x$ for
which both values occur infinitely often. Every \nbd $U$ of $e$
contains the pointwise stabilizer of some finite set. Choose a
transposition $u\in U$ interchanging two indices $i,j$ outside
this set with $x(i)\ne x(j)$. For $g\in G$ with $gi=1$ we have
$(gux)(1)\ne(gx)(1)$. Hence $\widetilde{x}$ is not left uniformly
continuous.

We say that a compact $G$-system $(G,X)$ is SUC
(\emph{strongly uniformly continuous})\index{SUC group}\index{topological group!SUC}
if every orbit map $\widetilde{x}$ is also left uniformly continuous.
We give the pointwise formulation.

\begin{defin} \label{d:SUC} \cite[Definition~4.2]{GM-NewAlg08} \
	\begin{enumerate}
		\item 	A uniform $G$-space $(X,\mu)$ is {\it strongly
			uniformly continuous at} $x_0 \in X$ (notation: $x_0 \in \SUC_X$)
		if for every $\varepsilon \in \mu$ there exists a neighborhood
		$U$ of $e \in G$ such that
		$$
		(gux_0,gx_0) \in  \eps
		$$
		for every $g\in G$ and every $u\in U$. Equivalently, the orbit
		map $\widetilde{x_0}\colon(G,\mathcal{L})\to(X,\mu)$ is uniformly
		continuous. If $\SUC_X=X$ we say that $X$ is {\it strongly
		uniformly continuous}.
		\item
		For a compact $G$-space $X$ we use its unique compatible
		uniformity $\mu_X$. By Lemma~\ref{l:right}, $x_0\in\SUC_X$
		iff $\widetilde{x_0}$ is uniformly continuous with respect to
		the Roelcke uniformity $\mathcal{L}\bigwedge\mathcal{R}$.
		Indeed, for $\eps\in\mu_X$ choose $\delta\in\mu_X$ with
		$\delta\circ\delta\subseteq\eps$. Left and right uniform
		continuity give a common \nbd $U$ of $e$ such that
		\[
		 (ugvx_0,gvx_0)\in\delta,\qquad (gvx_0,gx_0)\in\delta
		 \quad(g\in G,\ u,v\in U).
		\]
		The sets $UgU$ are the basic Roelcke neighborhoods of $g$.
		The converse follows by taking $u=e$. We denote by SUC the
		class of compact $G$-systems which are SUC at every point.
		\item
		A function $f\in C(X)$ on a $G$-space $X$ is {\it strongly
		uniformly continuous}\index{function!strongly uniformly continuous}%
		\index[t]{strongly uniformly continuous function}%
		\index[s]{$\SUC(G)$} (notation: $f\in\SUC(X)$) if
		$f=F\circ\nu$ for some $G$-compactification $\nu\colon X\to Y$
		where $Y$ is a compact SUC $G$-system with a jointly continuous
		action and $F\in C(Y)$.
		\item
		Let $x_1$ and $x_2$ be points of a $G$-space $X$. Write $x_1
		\stackrel{SUC} {\sim} x_2$ if these points cannot be separated by
		a SUC function on $X$. Equivalently, this means that these points
		have the same image under the \emph{universal SUC-compactification}
		$X\to X^{\SUC}$ (see Lemma~\ref{p:qLE}(1) below).
		We say that $X$ is \emph{SUC-trivial} if every member of
		$\SUC(X)$ is constant.
		\item
		For the left regular action of $G$ on itself we write
		$\SUC(G)$. Thus $f\in\SUC(G)$ iff $f(g)=F(gx_0)$ for some
		compact SUC $G$-system $X$, $x_0\in X$ and $F\in C(X)$.
		Indeed, one may replace $X$ by $\overline{Gx_0}$.
	\end{enumerate}

\end{defin}

\begin{lem} \label{l:SUC-s-UC}
	$\SUC(G) \subset \UC(G)$.
\end{lem}
\begin{proof}
	Let $f\in\SUC(G)$. Write $f(g)=F(gx_0)$ with $X$ a compact
	SUC $G$-system, $x_0\in X$ and $F\in C(X)$. By
	Definition~\ref{d:SUC} the orbit map $\widetilde{x_0}$ is both
	left and right uniformly continuous. Since $F$ is uniformly
	continuous on $X$, we have $f\in\UC(G)$.
\end{proof}

\begin{remark} \label{r:abelian}
	Recall that $G$ is a SIN group if $\mathcal{L}=\mathcal{R}$.
	In this case Lemma~\ref{l:right} implies that
	$X \in$ SUC for every compact $G$-space $X$.
	Every $f\in\RUC(X)$ comes from a compact $G$-system with
	a jointly continuous action (Proposition~\ref{f:X_f}(3)).
	Conversely, every function coming from such a system is in
	$\RUC(X)$ by Theorem~\ref{p:RUC-comp}. Thus for a SIN group
	$G$ we have $\SUC(X)=\RUC(X)$ for every $G$-space $X$ and
	$\SUC(G)=\UC(G)=\RUC(G)$. This applies, in particular, to
	abelian, discrete and compact groups. For example,
	$\SUC(\Z)=\RUC(\Z)=l_\infty(\Z)$, whereas
	$\Tame(\Z)\subsetneq l_\infty(\Z)$ by Remark~\ref{r:ex}(2),
	since $\Z$ is not precompact.
\end{remark}

If $\mu$ is a metrizable uniformity, then $(X,\mu)$ is uniformly
equicontinuous iff $\mu$ can be generated by a $G$-invariant metric.
Indeed, in the uniformly equicontinuous case, starting with a bounded
metric $d$ generating $\mu$, take
$d_G(x,y)=\sup_{g\in G}d(gx,gy)$ as in Lemma~\ref{l:UnifEquicUse}.
For individual points we have
$\SUC_X\supseteq LE_X\supseteq Eq_X$
(see Definition~\ref{d:1} and Lemma~\ref{l:LE}(2)).

We say that a $G$-compactification $\a\colon G\to Y$ is
{\em Roelcke\/} if its algebra $\Acal=\a^*C(Y)$ is contained in
$\UC(G)$. Equivalently, for the canonical compactification
$i\colon G\to G^{\UC}$ there exists a continuous $G$-map
$q\colon G^{\UC}\to Y$ such that $q\circ i=\a$.
We show below that $G\to G^{\SUC}$ is the largest right topological
semigroup compactification of $G$ dominated by $i$. Equivalently,
$\SUC(G)$ is the largest left m-introverted subalgebra of $\UC(G)$
(see Theorem~\ref{t:SUC} and Corollary~\ref{c:SUC}).

\begin{lem} \label{l:SUC} \
	\ben
	\item
	Let $f\colon  (X,\mu) \to (Y,\eta)$ be a uniformly continuous $G$-map.
	Then $f(\SUC_X) \subset \SUC_Y$.
	\item
	The class SUC is closed under products, closed subsystems and factors.
	\item
	Let $\alpha\colon  G \to Y$ be a Roelcke compactification.
	Then $\alpha(G) \subset \SUC_Y$.
	\item Let $X$ be a not necessarily compact $G$-space and $f \in
	\SUC(X)$. Then for every $x_0 \in X$ and every $\eps >0$ there
	exists a \nbd $U$ of $e$ such that
	$$
	|f(gux_0)-f(gx_0)| < \eps  \ \ \quad \forall \ (g,u) \in G \times
	U.
	$$
	\een
\end{lem}
\begin{proof}
	(1) For each entourage of $Y$ take its inverse image under
	$f\times f$ and apply Definition~\ref{d:SUC}(1) and equivariance.

	(2) A basic entourage of a product involves only finitely many
	coordinates, so we can intersect the corresponding neighborhoods
	of $e$. The assertion for closed subsystems follows by restriction.
	For factors apply (1), since a continuous map between compact
	spaces is uniformly continuous.

	(3) Since $\a^*C(Y)\subseteq\LUC(G)$, the map
	$\a\colon(G,\mathcal{L})\to(Y,\mu_Y)$ is uniformly continuous.
	Indeed, finitely many members of $C(Y)$ determine a basic
	entourage of $Y$. The left translations of $(G,\mathcal{L})$
	are uniformly equicontinuous, so every point of this space is
	SUC. Now apply (1).

	(4) Write $f=F\circ\nu$ as in Definition~\ref{d:SUC}(3).
	Apply the SUC condition at $\nu(x_0)$ to the entourage
	$\{(y,y')\in Y^2:|F(y)-F(y')|<\eps\}$ and use equivariance
	of $\nu$.
\end{proof}

The next lemma is a special case of the general construction in
Remark~\ref{r:univ} (see also \cite[Proposition~2.9(1)--(3)]{GM-hns06}).

\begin{lem} \label{p:qLE} \
	\ben
	\item
	The collection $\SUC(X)$ is a $G$-subalgebra of $\RUC(X)$ for every
	$G$-space $X$ and the corresponding Gelfand space
	$|\SUC(X)|=X^{\SUC}$ with the canonical compactification $j: X \to
	X^{\SUC}$ is the maximal SUC-compactification of $X$.
	\item
	A compact $G$-system $X$ is SUC if and only if $C(X)=\SUC(X)$.
	\item For every $f \in \RUC(X)$ we have
	$f \in \SUC(X)$ if and only if $X_f$ is SUC.
	\item
	$\SUC(G)$ is a {\it point-universal} closed $G$-subalgebra of
	$\RUC(G)$, invariant under both left and right translations.
	\item
	The canonical compactification $j\colon G\to G^{\SUC}$ is always a
	right topological semigroup compactification of $G$.
	\een
\end{lem}
\begin{proof}
	(1) The one-point system is SUC. By Lemma~\ref{l:SUC}(2) we
	can apply Remark~\ref{r:univ}(1) to the class SUC. In particular,
	$j^*C(X^{\SUC})=\SUC(X)$.

	(2) If $X$ is compact and SUC, use the identity compactification.
	Conversely, if $\SUC(X)=C(X)$, then $j$ separates points and is
	onto by compactness. Hence $j$ is an isomorphism.

	(3) By Proposition~\ref{f:X_f}(3), $X_f$ is a factor of every
	compact system from which $f$ comes, and $f$ itself comes from
	$X_f$. Apply Lemma~\ref{l:SUC}(2).

	(4) and (5). By Remark~\ref{r:univ}(2), $\SUC(G)$ is left
	m-introverted. In particular, taking the multiplicative mean
	$\delta_t$ gives the right translate $g\mapsto f(gt)$ for
	every $f\in\SUC(G)$ and $t\in G$. Left translation invariance
	follows from (1). Now apply Lemma~\ref{l:pu}(1),(2),(6).
\end{proof}

We need also the following link between SUC functions and cyclic
$G$-spaces.
The question ``when is $X_f$ a subset of $UC(G)$?" provides
another motivation for introducing the notion of strongly
uniformly continuous (SUC) functions (see Definition \ref{d:SUC}
and Theorem \ref{p:X_fin}).

\begin{lem} \label{l:wle=luc}
	Let $X$ be a $G$-space, $f \in \RUC(X)$ and $h \in X_f$. Then the
	following are equivalent: \ben
	\item
	$h \in \LUC(G)$.
	\item
	$h \in \UC(G)$.
	\item
	$h$, as a point in the $G$-flow $Y:=X_f$, is in $\SUC_Y$. \een
\end{lem}
\begin{proof}
	By Proposition~\ref{f:X_f}(1), $X_f\subseteq\RUC(G)$, so (1)
	and (2) are equivalent. Recall that $(gh)(t)=h(tg)$. Hence
	\[
	 |(guh)(t)-(gh)(t)|=|h(tgu)-h(tg)|.
	\]
	If $h\in\LUC(G)$, the right hand side is less than $\eps$ for
	all $t,g\in G$ whenever $u$ belongs to a suitable \nbd of $e$.
	This gives (3), since the uniformity of $X_f$ is the pointwise
	uniformity. Conversely, apply (3) to the single coordinate
	$t=e$ to obtain (1).
\end{proof}

The following result shows that $\SUC(X)$ can be described by
internal terms for every compact $G$-space $X$.

\begin{prop} \label{p:SUC(X)}
	Let $X$ be a compact $G$-space with a jointly continuous action
	and let $f\in C(X)$. The following conditions are equivalent. \ben
	\item  $f \in \SUC(X)$.
	\item
	For every $x_0 \in X$ and every $\eps >0$ there exists a \nbd $U$
	of $e$ such that
	$$
	|f(gux_0)-f(gx_0)| < \eps  \ \ \quad \forall \ (g,u) \in G \times
	U.
	$$
	\een
\end{prop}
\begin{proof}
	By joint continuity and compactness, $f\in\RUC(X)$.
	For (1) $\Rightarrow$ (2) use Lemma~\ref{l:SUC}(4).

	(2) $\Longrightarrow$ (1). By Lemmas~\ref{p:qLE}(3)
	and~\ref{l:wle=luc} it suffices to show that each
	$\om\in X_f$ belongs to $\LUC(G)$. Since $X$ is compact,
	$f_{\sharp}\colon X\to X_f$ is onto. Take $x_0\in X$ with
	$f_{\sharp}(x_0)=\om$. Then for the \nbd $U$ in (2) we have
	\[
	 |\om(gu)-\om(g)|=|f(gux_0)-f(gx_0)|<\eps
	 \qquad(g\in G,\ u\in U),
	\]
	as required.
\end{proof}

Recall the notation $(fg)(x)=f(gx)$ and $(gf)(x)=f(xg)$ for translations on $G$.

\begin{thm} \label{t:SUC}
	Let $\a=\a_{\Acal}\colon G\to S$ be a $G$-compactification of
	$G$ such that the corresponding left $G$-invariant subalgebra
	$\Acal$ of $\RUC(G)$ is also right $G$-invariant. On the Gelfand
	space $S=G^{\Acal}\subseteq\Acal^*$ the induced left and right
	actions $\pi_l$ and $\pi_r$ are given by
	\[
	 (gs)(f)=s(fg),\qquad (sg)(f)=s(gf)
	 \quad(s\in S,\ g\in G,\ f\in\Acal).
	\]
	Consider the following conditions. \ben
	\item
	$\mathcal{A} \subset \UC(G)$ (that is, $\a \colon  G \to S$ is a Roelcke
	compactification).
	\item
	The induced right action $S\times G\to S$, $(s,g)\mapsto sg$,
	is jointly continuous.
	\item
	$\mathcal{A} \subset \SUC(G)$.
	\een
	Then
	\bit
	\item
	[(a)] $(1)\Longleftrightarrow(2)$ and $(3)\Longrightarrow(1)$.
	\item
	[(b)] If $\a\colon G\to S$ is a right topological semigroup
	compactification, all three conditions are equivalent.
	\eit
\end{thm}
\begin{proof}
	(a) For fixed $g$ the translations on $\Acal$ are unital algebra
	automorphisms. Their adjoints preserve $S$ and are weak star
	continuous there. On the dense image of $G$ we have
	\[
	 g\a(x)=\a(gx),\qquad \a(x)g=\a(xg).
	\]
	Thus the action identities and $(g_1s)g_2=g_1(sg_2)$ follow by
	continuity in $s$. The left action is jointly continuous since
	$\Acal\subseteq\RUC(G)$.

	(1) $\Longrightarrow$ (2). For $f\in\Acal\subseteq\LUC(G)$
	the map $g\mapsto gf$ is norm continuous. If $s_i\to s$ in $S$
	and $g_i\to g$ in $G$, then
	\[
	 |(s_ig_i)(f)-(sg)(f)|
	 \leq\|g_if-gf\|_\infty+|s_i(gf)-s(gf)|\longrightarrow0.
	\]
	This proves joint continuity in the weak star topology of $S$.

	(2) $\Longrightarrow$ (1). For $f\in\Acal$ put
	$\widehat f(s)=s(f)$. Joint continuity of the right action and
	compactness of $S$ imply that for each $g_0\in G$,
	\[
	 \|gf-g_0f\|_\infty
	 =\sup_{s\in S}|\widehat f(sg)-\widehat f(sg_0)|
	 \longrightarrow0\qquad(g\to g_0).
	\]
	The equality follows from density of $\a(G)$. Hence
	$\Acal\subseteq\LUC(G)\cap\RUC(G)=\UC(G)$.
	Finally, (3) $\Longrightarrow$ (1) follows from
	Lemma~\ref{l:SUC-s-UC}.

	(b) Now $sg=s\a(g)$, since both sides are continuous in $s$
	and agree on $\a(G)$. Likewise $gs=\a(g)s$ by continuity of
	left multiplication by $\a(g)$. To prove (1) $\Longrightarrow$ (3),
	observe that $\a(e)$ is the identity of $S$ and belongs to
	$\SUC_S$ by Lemma~\ref{l:SUC}(3). For every $s\in S$ the
	right translation $r_s\colon S\to S$, $p\mapsto ps$, is a
	continuous $G$-map. By Lemma~\ref{l:SUC}(1),
	$s=r_s(\a(e))\in\SUC_S$. Thus $S$ is SUC, proving (3).
\end{proof}

\begin{cor} \label{c:SUC}
	The $G$-compactification $j\colon G\to G^{\SUC}$ is a right
	topological semigroup compactification of $G$ for which the
	right action $G^{\SUC}\times G\to G^{\SUC}$ is also jointly
	continuous.
\end{cor}
\begin{proof}
	Apply Lemma~\ref{p:qLE}(4),(5). Since $\SUC(G)\subseteq\UC(G)$
	by Lemma~\ref{l:SUC-s-UC}, Theorem~\ref{t:SUC}(a) gives joint
	continuity of the right action.
\end{proof}

\begin{cor} \label{p:CUSUC}
	The following conditions are equivalent:
	\ben
	\item
	$i \colon  G \to G^{\UC}$ is a right topological semigroup
	compactification.
	\item
	$(G^{\UC},i(e))$ is a point-universal $G$-system.
	\item
	$G^{\UC}$ is $\SUC$.
	\item
	$\SUC(G)=\UC(G)$.
	\een
\end{cor}
\begin{proof}
	The equivalence (1) $\Longleftrightarrow$ (2) follows from
	Lemma~\ref{l:pu}. Applying Theorem~\ref{t:SUC}(b) to
	$\Acal=\UC(G)$ and using Lemma~\ref{l:SUC-s-UC} gives
	(1) $\Longrightarrow$ (4). Conversely, (4) implies (1) by
	Corollary~\ref{c:SUC}. By Lemma~\ref{p:qLE}(1), (4) implies (3).
	If (3) holds, then every $f\in\UC(G)$ comes from the SUC
	system $G^{\UC}$, proving (4).
\end{proof}

Two interesting examples are the Polish groups $U(H)$, with the
strong operator topology on the unitary group of an infinite-dimensional
separable complex Hilbert space $H$, and $S(\N)$, with the topology
of pointwise convergence. In both cases
$\WAP(G)=\SUC(G)=\UC(G)$ (see Remark~\ref{r:UnitaryGr},
Example~\ref{e:unit} and \cite[Theorem~12.2(1)]{GM-NewAlg08}).
Neither group is SIN (compare Remark~\ref{r:abelian}).

For the next result see also Veech \cite[Section 5]{V}.

\begin{thm} \label{p:X_fin}
	Let $X$ be a $G$-space and $f\in\RUC(X)$. The following
	conditions are equivalent. \ben
	\item
	$X_f \subset \UC(G)$.
	\item
	$(G,X_f)$ is $\SUC$.
	\item
	$f \in \SUC(X)$. \een
\end{thm}
\begin{proof}
	By Lemma~\ref{l:wle=luc}, a point $h\in X_f$ is SUC in $X_f$
	iff $h\in\UC(G)$. This gives (1) $\Longleftrightarrow$ (2).
	For (2) $\Longleftrightarrow$ (3) apply Lemma~\ref{p:qLE}(3).
\end{proof}

\sk
\subsection{SUC, homogeneity and the epimorphism problem} \label{s:SUC-epic}

We say that a $G$-space $X$ is a \emph{coset $G$-space} if it is
$G$-isomorphic to the usual coset $G$-space $G/H$ where $H$ is a
closed subgroup of $G$ and $G/H$ is equipped with the quotient
topology. We say that a $G$-space $X$ is \emph{homogeneous} if for
every $x,y \in X$ there exists $g \in G$ such that $gx=y$. A
homogeneous $G$-space $X$ is a coset $G$-space iff the orbit map
$\widetilde{x}\colon G\to X$ is open for some (equivalently, every)
$x\in X$. This is also equivalent to $\widetilde{x}$ being a quotient
map. Indeed, in the latter case the induced continuous bijection
$G/St(x)\to X$, $gSt(x)\mapsto gx$, is a homeomorphism, and the
projection $G\to G/St(x)$ is open (Example~\ref{e:gr-unif}).
By Effros's theorem (Fact~\ref{f:Effros}), every homogeneous
$G$-space with $G$ and $X$ Polish is a coset $G$-space.

\begin{prop} \label{hom}
	Let $X=G/H$ be a compact coset $G$-space. \ben
	\item
	If $X$ is $\SUC$ then $X$ is equicontinuous (that is, almost
	periodic).
	\item
	$\SUC(X)=\AP(X)$.
	\een
\end{prop}
\begin{proof}
	(1) Let $x_0H\in G/H$ and $\eps\in\mu_X$. By
	Definition~\ref{d:SUC} there exists a \nbd $U$ of $e$ such that
	\[
	 (gux_0H,gx_0H)\in\eps\qquad(g\in G,\ u\in U).
	\]
	Since the orbit map is open, $O=Ux_0H$ is a \nbd of $x_0H$.
	Thus $(gxH,gx_0H)\in\eps$ whenever $xH\in O$ and $g\in G$.
	This proves equicontinuity at every point of $X$.

(2) Every equicontinuous compact $G$-space is SUC, so
$\AP(X)\subseteq\SUC(X)$ (see Definition~\ref{d:WAP}).
Conversely, for $f\in\SUC(X)$, Lemma~\ref{l:SUC}(4) and openness
of the orbit maps give equicontinuity of $fG$ at each $x\in X$,
as in (1). Hence $fG$ is relatively norm compact by Ascoli's theorem.
\end{proof}

Next we discuss a connection between SUC, free topological
$G$-groups and the \emph{epimorphism problem}. We use Pestov's
criterion for epimorphisms, Fact~\ref{pest}.

Recall that
for a $G$-space $X$ and points $x_1, x_2 \in X$ we write $x_1
\stackrel{Aut} {\sim} x_2$ if these two points have the same image
under the canonical $G$-map $X \to F_G(X)$.
Suppose that $X$ admits a bounded compatible $G$-invariant metric.
By Proposition~\ref{l:AE} there exists an equivariant isometric
embedding $j\colon X\to E$ into a Banach $G$-space $E$. Its additive
group is a topological $G$-group. By the universal property of
$F_G(X)$, $j$ factors through the canonical map $X\to F_G(X)$.
Hence $x_1\stackrel{Aut}{\sim}x_2$ iff $x_1=x_2$. For the uniform
version see Proposition~\ref{p:UnifEqEmb}.

\begin{thm} \label{t:epic}
	Let $H$ be a closed subgroup of $G$.
	\ben
	\item
	If $x_1 \stackrel{Aut} {\sim} x_2$ for $x_1, x_2$ in the $G$-space
	$X:=G/H$ then $x_1 \stackrel{SUC} {\sim} x_2$.
	\item
	If the inclusion $H \hookrightarrow G$ is an epimorphism then the
	coset $G$-space $G/H$ is $\SUC$-trivial. \een
\end{thm}
\begin{proof}
	(1) Suppose that $f\in\SUC(X)$ separates $x_1$ and $x_2$.
Define $\Phi\colon X\to\ell_\infty(G)$ by $\Phi(x)(g)=f(gx)$.
By Lemma~\ref{l:SUC}(4), $\|\Phi(ux)-\Phi(x)\|_\infty\to0$ as
$u\to e$. Since the orbit maps are open, $\Phi$ is norm continuous.
The isometric action $(h\varphi)(g)=\varphi(gh)$ satisfies
$h\Phi(x)=\Phi(hx)$. Hence it is strongly continuous on the closed
linear span of $\Phi(X)$, by linearity, density and isometry.
Taking the additive $G$-group of this Banach space, we see that
$\Phi$ factors through $X\to F_G(X)$. Evaluation at $e$ recovers
$f$, so $x_1,x_2$ have distinct images in $F_G(X)$.

	(2) If $H\hookrightarrow G$ is an epimorphism, then by
	Fact~\ref{pest} the canonical map $G/H\to F_G(G/H)$ is
	constant. By (1), $x_1\stackrel{SUC}{\sim}x_2$ for every
	$x_1,x_2\in G/H$. Hence every SUC function on $G/H$ is constant.
\end{proof}

\begin{remark} \label{r:epic} \
	\ben
	\item
	The converse to Theorem~\ref{t:epic}(2) fails. Take
	$G=H_+[0,1]$ and $H=\{e\}$. By Theorem~\ref{interval}, $G/H$
	is SUC-trivial, whereas the identity and trivial homomorphisms
	of $G$ into itself agree on $H$.
	\item
	Let $G=H(\mathbb{T})$ and $K=H_+(\mathbb{T})$, with the
	compact-open topology. For either group the circle is the
	coset space of the stabilizer $St(z)$ of any $z\in\mathbb{T}$,
	since rotations give a continuous section of the orbit map.
	Every continuous $G$-map from $\mathbb{T}$ into a topological
	$G$-group is constant (see Remark~\ref{non-aut} and
	\cite[Example~3.7]{Me-FreeTGr96}).

	We verify the same assertion for $K$. Choose an
	orientation-reversing involution $r\in G$. Then
	$G=K\rtimes\langle r\rangle$. The subgroup $K$ is open since
	preserving the cyclic order of a fixed triple of distinct
	points is an open condition. Let $\phi\colon\mathbb{T}\to Y$ be a
	continuous $K$-map into a topological $K$-group $Y$. Define an
	action on $Y\times Y$ by
	\[
	 k(y_1,y_2)=(ky_1,(rkr)y_2)\quad(k\in K),\qquad
	 r(y_1,y_2)=(y_2,y_1).
	\]
	The interchange of coordinates conjugates the action of $k$
	to that of $rkr$. Thus we have an action of $G$ by
	automorphisms, continuous since $K$ is open. Now
	\[
	 \Phi\colon\mathbb{T}\to Y\times Y,\qquad
	 \Phi(x)=(\phi(x),\phi(rx))
	\]
	is a continuous $G$-map. Indeed, $rk=(rkr)r$ gives
	$K$-equivariance and $r^2=e$ gives $r$-equivariance. Hence
	$\Phi$ is constant and so is $\phi$.

	Thus the canonical maps of $\mathbb{T}$ into $F_G(\mathbb{T})$
	and $F_K(\mathbb{T})$ are constant. Both groups are infinite
	cyclic and discrete with trivial action (see the discussion
	following Fact~\ref{pest}). By Fact~\ref{pest} the inclusion
	of the point stabilizer is an epimorphism in each case. Hence
	both actions on the circle are SUC-trivial by
	Theorem~\ref{t:epic}(2).
	\item
	By a result of Nummela \cite{Num}, if $G$ is a SIN group, the
	inclusion of a closed proper subgroup $H\hookrightarrow G$ is
	not an epimorphism (see also \cite[Remark~5.3(3)]{GM-NewAlg08}).
	Indeed, by Remark~\ref{r:abelian},
	$\SUC(G/H)=\RUC(G/H)$. The compatible right uniformity of
	$G/H$ (Example~\ref{e:gr-unif}) is separated since $H$ is
	closed. Its bounded uniformly continuous real functions
	separate points and belong to $\RUC(G/H)$, since $ux$ and
	$x$ are uniformly close for all $x\in G/H$ as $u\to e$.
	Thus $G/H$ is not SUC-trivial. Apply Theorem~\ref{t:epic}(2).
	\een
\end{remark}

\begin{remark}\label{r:SUC-trivial-adj}
For $H_+[0,1]$ and $\Is(\U_1)$, SUC-triviality implies that
every adjoint continuous representation is trivial, in particular
every strongly continuous representation on an Asplund space
(Theorem~\ref{t:conclusions}).
\end{remark}

\begin{defin} \label{d:adj} \
	\ben
	\item
	Let $(h,\a)$ be a representation of a $G$-space $X$ on a Banach
	space $V$ as in Definition~\ref{d:repr}. We say that $(h,\a)$,
	or the strongly continuous co-representation $h\colon G\to\Is(V)$,
	is \emph{adjoint continuous}\index{representation!adjoint continuous}%
	\index[t]{adjoint continuous co-representation} if the dual action
	\[
	 G\times V^*\to V^*,\qquad (g,\psi)\mapsto g\psi=h(g)^*\psi,
	 \qquad (g\psi)(v)=\psi(vg),
	\]
	is jointly continuous for the norm topology on $V^*$.
	Equivalently, every orbit map $g\mapsto g\psi$ is norm continuous,
	since $G$ acts by isometries. This is the dual left action
	of Definition~\ref{d:dual} for the left action
	$(g,v)\mapsto h(g^{-1})v$ on $V$.
	\item
	Denote by ${\mathcal Adj}$ the class of compact $G$-systems which
	admit a proper adjoint continuous representation on some Banach
	space $V$. By Theorem~\ref{t:dual}, $RN\subseteq{\mathcal Adj}$.
	In particular, every compact metrizable HNS $G$-system with a
	jointly continuous action belongs to ${\mathcal Adj}$
	(Theorem~\ref{t:GMU2}).
	\item
	Denote by ${\adj}(G)$\index[s]{${\adj}(G)$} the collection of functions on $G$ which
	come from compact $G$-systems in ${\mathcal Adj}$. Thus
	$f\in{\adj}(G)$ iff there exist $X\in{\mathcal Adj}$, $x_0\in X$
	and $F\in C(X)$ such that
	\[
	 f(g)=F(gx_0)\qquad (g\in G).
	\]
	\item
	Denote by $m_{\adj}(G)$\index[s]{$m_{\adj}(G)$} the collection of all matrix coefficients%
	\index[t]{matrix coefficient!adjoint continuous co-representation}
	\[
	 m_{v,\psi}(g)=\lan vg,\psi\ran=\lan v,g\psi\ran
	 \qquad (v\in V,\ \psi\in V^*)
	\]
	of adjoint continuous co-representations $h\colon G\to\Is(V)$
	on Banach spaces $V$.
	\een
\end{defin}

\begin{prop} \label{mat-qLE}
	For every topological group $G$ we have
	\[
	 \Asp(G)\subseteq m_{\adj}(G)\subseteq{\adj}(G).
	\]
\end{prop}
\begin{proof}
	By Theorem~\ref{t:matTame}(i), every $f\in\Asp(G)$ is a matrix
	coefficient of a strongly continuous co-representation $h$ on an
	Asplund space $V$. Apply Theorem~\ref{t:dual} to the left action
	$(g,v)\mapsto h(g^{-1})v$. Its dual action is
	$(g,\psi)\mapsto h(g)^*\psi$, so $h$ is adjoint continuous.

	For the second inclusion let $f=m_{v,\psi}\in m_{\adj}(G)$.
	The weak star compact space $X=cl_{w^*}(G\psi)$ is contained in
	$\|\psi\|B_{V^*}$. The dual action on this ball is jointly weak
	star continuous by strong continuity of $h$ and boundedness of
	the ball. Thus the inclusion $X\hookrightarrow V^*$ gives a
	proper adjoint continuous representation. Now $f(g)=F(g\psi)$,
	where $F(x)=\lan v,x\ran$ for $x\in X$.
\end{proof}

\sk
\section{Dynamical complexity and extreme properties of the group \texorpdfstring{$H_+[0,1]$}{H+[0,1]}} \label{s:SUC-hierarchy}

\emph{Locally equicontinuous functions}
\sk

Glasner and Weiss \cite[p.~346]{GW2} introduced local equicontinuity
for cascades on compact metric spaces. For the following general
formulation see \cite[Definition~5.7(2)]{GM-hns06} and
\cite[Definition~7.7]{GM-NewAlg08}.

\begin{defn} \label{d:1}
	Let $(X,\mu)$ be a uniform $G$-space.
	A point $x_0 \in X$ is a point of {\it local equicontinuity}%
	\index[t]{local equicontinuity}
	(notation: $x_0 \in
	LE_X$) if $x_0$ is a point of equicontinuity
	(Definition~\ref{d:un-def}) in the uniform $G$-subspace
	$\overline{Gx_0}$. For $Y=Gx_0$ we have
	$x_0\in LE_X$ iff $x_0\in LE_Y$ iff $x_0\in Eq_Y$
	(see Lemma~\ref{l:LE}(1)). If $LE_X=X$, then $X$ is
	{\it locally equicontinuous} (LE).

	A function $f\in C(X)$ on a $G$-space $X$ is
	\emph{locally equicontinuous}\index{function!locally equicontinuous}
	(notation $f\in LE(X)$) if $f=F\circ\nu$ for some
	$G$-compactification $\nu\colon X\to Y$ into a compact LE
	$G$-system with a jointly continuous action and some $F\in C(Y)$.
	For $X=G$ this means equivalently that $f(g)=F(gy_0)$
	for some such $Y$, $y_0\in Y$ and $F\in C(Y)$. Indeed, one can
	replace $Y$ by $\overline{Gy_0}$.
\end{defn}

\begin{lem} \label{l:LE} \
	\ben
	\item
	Let $Y$ be a dense $G$-subspace of $(X,\mu)$ and $y_0 \in Y$. Then
	$y_0 \in Eq_X$ if and only if $y_0 \in Eq_Y$.
	\item
	$\SUC_X \supseteq LE_X \supseteq Eq_X$.
	\item
	$\SUC(X) \supseteq LE(X)$.
	\een
\end{lem}
\begin{proof}
	(1)
	Let $\eps \in \mu$. There exists $\delta \in \mu$ such that
	$\delta$ is a closed subset of $X\times X$ and $\delta \subset
	\eps$. If $y_0 \in Eq_Y$ there exists an open set $U$ in $X$ such
	that $y_0 \in U$ and $(gy,gy_0) \in \delta$ for all $y \in U \cap
	Y$ and $g \in G$. Since $Y$ is dense in $X$ and $U$ is open we
	have $U \subset {\cls}(U\cap Y)$. Since every $g$-translation $X
	\to X, \ x \mapsto gx$ is continuous and $\delta$ is closed we get
	$(gx,gy_0) \in \delta \subset \eps$ for every $g \in G$ and $x \in
	U$. The converse follows by restriction.

	(2) Let $x_0\in LE_X$. For every $\eps\in\mu$ there exists a
	neighborhood $O$ of $x_0$ \emph{in $\overline{Gx_0}$} such that
	$(gx,gx_0)\in\eps$ for every $x\in O$ and $g\in G$. By continuity
	of the orbit map choose a neighborhood $U$ of $e$ with
	$Ux_0\subseteq O$. Then $(gux_0,gx_0)\in\eps$ for every $g\in G$
	and $u\in U$. Thus $x_0\in\SUC_X$. Clearly $Eq_X\subseteq LE_X$.

	(3) By (2) every compact LE system is SUC. Now apply
	Definitions~\ref{d:SUC}(3) and~\ref{d:1}.
\end{proof}

The class of compact LE $G$-systems is closed under subsystems and
products. Indeed, the projection of $\overline{Gx}$ into each factor
is contained in $\overline{Gx_i}$, and a basic entourage involves only
finitely many coordinates. By Remark~\ref{r:univ}(1),(2) and
Lemma~\ref{l:pu}, $LE(X)$ is a uniformly closed unital $G$-subalgebra
of $\RUC(X)$, defines the maximal LE-compactification $X\to X^{LE}$
and, for $X=G$, $LE(G)$\index[s]{$LE(G)$} is point-universal.
See also \cite[Propositions~2.9 and~5.13]{GM-hns06}.
Moreover, $\Asp(X)\subseteq LE(X)$
\cite[Lemma~9.8(2)]{GM-hns06}.

We recall why the LE property is preserved under factors
\cite[Proposition~5.14]{GM-hns06}. Let $\pi\colon X\to Y$ be an
onto homomorphism of compact $G$-systems with $X$ LE. Fix $y_0\in Y$.
Replacing $Y$ by $\overline{Gy_0}$ and $X$ by its inverse image,
we may assume that $y_0$ is transitive. By compactness and Zorn's
lemma there exists a closed invariant subset $X_0$ minimal among
those mapping onto $Y$ (intersect a chain in each fiber).
For every $x\in X_0$ over $y_0$, $\overline{Gx}$ maps onto $Y$,
so $\overline{Gx}=X_0$ and $x\in Eq_{X_0}$. Given an entourage
$\eps$ of $Y$, choose for each such $x$ an open neighborhood $U_x$
in $X_0$ such that $(\pi(gz),gy_0)\in\eps$ for all $z\in U_x$ and
$g\in G$, using the inverse image of $\eps$ under $\pi\times\pi$.
Put $U=\bigcup_x U_x$. Then $Y\setminus\pi(X_0\setminus U)$ is a
neighborhood of $y_0$ on which $(gy,gy_0)\in\eps$ for every $g\in G$.
This proves the assertion.

\begin{thm} \label{l:LEand} \cite{GM-hns06} \
	Let $X$ be a $G$-space. For $f \in \RUC(X)$ the following
	conditions are equivalent: \ben
	\item
	$f \in LE(X)$.
	\item
	$(G,X_f)$ is LE.
	\item
	$X_f$ is \emph{orbitwise light} in $\RUC(G)$ (that is, for every
	function $\psi \in X_f$ the pointwise and norm topologies coincide
	on the orbit $G\psi$).
	\een
\end{thm}
\begin{proof}
	If $f\in LE(X)$, then $X_f$ is a factor of a compact LE system
	by Proposition~\ref{f:X_f}. Hence $X_f$ is LE by the factor
	property above. Conversely, $f$ comes from $X_f$ by evaluation
	at $e$. This proves (1) $\Longleftrightarrow$ (2)
	(see also \cite[Corollary~5.15(1)]{GM-hns06}).
	For (2) $\Longleftrightarrow$ (3) see
	\cite[Lemma~5.8(2),(4)]{GM-hns06}. Indeed, the translates
	of $d(\varphi,\psi)=|\varphi(e)-\psi(e)|$ generate the pointwise
	uniformity of $X_f$, and
	\[
	 \sup_{g\in G}d(g\varphi,g\psi)=\|\varphi-\psi\|_\infty.
	\]
	Thus equicontinuity at each point relative to its orbit means
	precisely that the pointwise and norm topologies coincide on
	that orbit (Lemma~\ref{l:LE}(1)).
\end{proof}

\sk

\begin{thm} \label{l:inclusions} (Dynamical hierarchy)
	\begin{enumerate}
		\item
		Let $X$ be a (not necessarily compact) $G$-space. We have the
		following chain of inclusions of $G$-subalgebras:
		$$
		\RUC(X)\supseteq\SUC(X)\supseteq LE(X)\supseteq\Asp(X)
		\supseteq\WAP(X)\supseteq AP(X)
		$$
		and the corresponding chain of $G$-factor maps
		$$
		\beta_G X \to X^{\SUC} \to X^{LE} \to X^{\Asp} \to X^{\WAP} \to X^{
			AP}.
		$$
		\item
		For every topological group $G$ we have the following chain of
		inclusions of $G$-subalgebras:
		\[
		\begin{aligned}
		\RUC(G)&\supseteq\UC(G)\supseteq\SUC(G)\supseteq{\adj}(G)\\
		       &\supseteq LE(G)\supseteq\Asp(G)\supseteq\WAP(G)\supseteq AP(G)
		\end{aligned}
		\]
		and the corresponding chain of $G$-factor maps
		\[
		\begin{aligned}
		G^{\RUC}&\to G^{\UC}\to G^{\SUC}\to G^{\adj}\\
		        &\to G^{LE}\to G^{\Asp}\to G^{\WAP}\to G^{AP}.
		\end{aligned}
		\]
		More precisely, as linear spaces we have
		\[
		 LE(G)\subseteq m_{\adj}(G)\subseteq{\adj}(G).
		\]
	\end{enumerate}
\end{thm}
\begin{proof}
	(1) By Theorem~\ref{c-waplight}, $\WAP(X)\subseteq\RUC(X)$.
	Thus $AP(X)\subseteq\WAP(X)\subseteq\Asp(X)$ by the inclusions
	for jointly continuous compactifications in Chapter~\ref{s:SmallFam}.
	For $\Asp(X)\subseteq LE(X)$ see \cite[Lemma~9.8(2)]{GM-hns06}.
	Indeed, if $f$ is Asplund, then $X_f$ is norm fragmented
	(Theorem~\ref{r:hierarchy} below). The translations are isometries,
	so $X_f$ is orbitwise light by Proposition~\ref{p:techn0}(2).
	Now use Theorem~\ref{l:LEand} and Lemmas~\ref{l:LE} and~\ref{p:qLE}.

	(2) Use (1) and Lemma~\ref{l:SUC-s-UC}. For the inclusions
	\[
	 LE(G)\subseteq m_{\adj}(G)\subseteq{\adj}(G)\subseteq\SUC(G)
	\]
	see Theorem~\ref{t:LE-adj}(1), Proposition~\ref{mat-qLE} and
	Corollary~\ref{c:adjisSUC}. That ${\adj}(G)$ is a closed
	$G$-subalgebra follows from Theorem~\ref{t:adj-coeff} and
	Proposition~\ref{p:adj-algebra}. In both cases the inclusions
	of algebras induce the indicated factor maps.
\end{proof}

\begin{remark} \label{r:SUC-semigroups}
	The compactifications $G^{AP}$ and $G^{\WAP}$ of $G$ are
	respectively a {\em topological group} and a {\it semitopological
		semigroup}. The compactifications $G^{\RUC}$ and $G^{\Asp}$ are
	right topological semigroup compactifications of $G$
	\cite[Proposition~5.13(3)]{GM-hns06}. The same holds for $G^{LE}$
	by point-universality and Lemma~\ref{l:pu}, for $j\colon G\to
	G^{\SUC}$ by Lemma~\ref{p:qLE}(5), and for $G\to G^{\adj}$.
	In fact, the latter is an operator compactification
	(Corollary~\ref{c:adj-max}). Below (Theorem~\ref{t:conclusions}(5))
	we show that the {\it Roelcke compactification}
	$i\colon G\hookrightarrow G^{\UC}$ (which is always
	proper by Lemma~\ref{l:diag}) is not in general a right
	topological semigroup compactification. That is, $\UC(G)$ is not in
	general point-universal.
\end{remark}

We sum up the dynamical properties of $f\in\RUC(X)$ in terms of
the cyclic system $X_f\subseteq\RUC(G)$
(cf.~\cite[Remark~9.13]{GM-hns06}, \cite[Theorem~7.12]{GM-NewAlg08}).
Here $X_f$ carries the topology $\tau_p$ of pointwise convergence.
Norm fragmentation refers to the map
$\operatorname{id}\colon(X_f,\tau_p)\to(X_f,\|\cdot\|_\infty)$,
and weak compactness to the weak topology of the Banach space $\RUC(G)$.

\begin{thm} \label{r:hierarchy}
	For every $G$-space $X$ and $f\in\RUC(X)$ we have
	\begin{align*}
	 X_f\text{ is norm compact}&\Longleftrightarrow f\text{ is AP},\\
	 X_f\text{ is weakly compact}&\Longleftrightarrow f\text{ is WAP},\\
	 X_f\text{ is norm fragmented}&\Longleftrightarrow f\text{ is Asplund},\\
	 X_f\text{ is orbitwise light}&\Longleftrightarrow f\text{ is LE},\\
	 X_f\subseteq\UC(G)&\Longleftrightarrow f\text{ is SUC}.
	\end{align*}
\end{thm}
\begin{proof}
	For the first three equivalences see
	\cite[Theorems~7.1, 7.2 and~7.6]{GM-NewAlg08}. In applying
	\cite[Theorem~9.12]{GM-hns06} in the Asplund case one may pass
	to the extension $\widetilde f$ on $\beta_G X$. Indeed,
	$X_{\widetilde f}=X_f$ by density, and $f$ is Asplund iff
	$\widetilde f$ is Asplund by the universal property of $\beta_G X$
	and Definition~\ref{d:AspTameComes}. The last two equivalences
	are Theorems~\ref{l:LEand} and~\ref{p:X_fin}.
\end{proof}

For $X=G$ it is instructive to compare the cyclic compactification
$X_f$\index[s]{$X_f$} with its affine counterpart
$Q_f=\overline{\operatorname{co}}^{\,p}(X_f)$%
\index[s]{$Q_f$}\index[t]{cyclic affine compactification}
(Lemma~\ref{l:f-introtype}(3)). For $f\in\RUC(G)$ we have
\[
 \begin{aligned}
 X_f\subseteq\UC(G)&\quad\Longleftrightarrow\quad f\in\SUC(G),\\
 Q_f\subseteq\UC(G)&\quad\Longleftrightarrow\quad f\in m_{\adj}(G).
 \end{aligned}
\]
See Theorems~\ref{p:X_fin} and~\ref{t:adj-coeff}. The passage from
$X_f$ to $Q_f$ is essential. For the function $p$ of
Theorem~\ref{t:adj-proper-SUC} we have $X_p\subseteq\UC(G)$ whereas
$Q_p\not\subseteq\UC(G)$.

In the terminology of Definitions~\ref{def-day} and~\ref{d:intro-gen},
$m_{\adj}(G)$ is the largest left introverted linear subspace of
$\UC(G)$, ${\adj}(G)$ is the largest intro-generated subalgebra of
$\UC(G)$ and $\SUC(G)$ is the largest left m-introverted subalgebra
of $\UC(G)$ (Theorem~\ref{t:adj-coeff} and Corollary~\ref{c:adj-max}).
By Theorem~\ref{t:conditions-new} this distinction explains why
$G\to G^{\adj}$ is always an operator compactification while
$G\to G^{\SUC}$ need not be one (Corollary~\ref{c:adj-nonintro}).

\begin{example} \label{e:unit}
	Let $G=U(H)=\Is(H)$ be the unitary group of an infinite-dimensional
	complex Hilbert space $H$, with the strong operator topology.
	For separable $H$ this is a Polish group. We have
	\[
	 \UC(G)=\SUC(G)={\adj}(G)=m_{\adj}(G)=LE(G)=\Asp(G)=\WAP(G).
	\]
	Indeed, Uspenskij \cite{Us-un} identifies the completion of
	$(G,\mathcal L\bigwedge\mathcal R)$ with the compact semitopological
	semigroup $\Theta(H)_w$ of linear contractions with the weak
	operator topology (see also \cite[Example~4.2]{Usp-comp}).
	Thus $G^{\UC}=\Theta(H)_w$. By the universal property of
	$G^{\WAP}$ the compactification $G\to G^{\UC}$ factors through
	$G\to G^{\WAP}$. Hence $\UC(G)\subseteq\WAP(G)$ and the assertion
	follows from Theorem~\ref{l:inclusions}(2). See also
	Remark~\ref{r:UnitaryGr}.

	For separable $H$ one can see directly that $\Theta(H)_w$ is
	a reflexively representable $G$-space. For a dense sequence
	$(x_n)_{n\geq1}$ in $B_H$ the map
	$T\mapsto (2^{-n}Tx_n)_{n\geq1}$ embeds it equivariantly into
	the weak unit ball of the real Hilbert space underlying
	$\ell_2(H)$ with the diagonal action. Indeed the coordinates are
	weakly continuous and separate points,
	and the tails tend to zero in norm uniformly in $T$.
	For the semigroup embedding criterion see
	\cite[Fact~5.2]{Me-FRepres03}.
\end{example}

\sk

We turn to semisimple Lie groups. Recall our notation
$R_gf(x)=f(xg)$ and $L_gf(x)=f(gx)$. For $f\in\RUC(G)$,
$X_f=\overline{\{R_gf:g\in G\}}^{\,p}$. By Theorem~\ref{p:X_fin},
\[
 \mathcal C_u:=\{f\in\UC(G):X_f\subseteq\UC(G)\}=\SUC(G).
\]
For this class see Veech \cite[\S5]{V}. Let $G$ be a connected
semisimple Lie group with finite center and without compact factors.
Write $\mathfrak g=\bigoplus_{j=1}^r\mathfrak g_j$ for the decomposition
of its Lie algebra into real simple ideals. The adjoint homomorphism
\[
 \rho=(\rho_1,\ldots,\rho_r)\colon G\longrightarrow
 G_1\times\cdots\times G_r,\qquad
 \rho_j(g)=\operatorname{Ad}(g)|_{\mathfrak g_j},
\]
onto the product of the connected adjoint simple groups has kernel
$Z(G)$. We write $g_n\to_s\infty$ if $\rho_j(g_n)$ leaves every
compact subset of $G_j$ for each $j$.

\begin{thm} \label{t:veech}
	\emph{(Veech, see \cite[Theorem~7.14]{GM-NewAlg08} referring to
	\cite[Proposition~5.4]{V}.)}
	Let $G$ be as above, $f\in\mathcal C_u$ and $g_n\to_s\infty$.
	If $h(x)=\lim_n f(xg_n)$ exists for every $x\in G$, then $h$ is
	constant.
\end{thm}

The condition $g_n\to_s\infty$ is important. For instance, on a
product of two noncompact simple groups a nonconstant function
$f(x_1,x_2)=\varphi(x_1)$ with $\varphi\in C_0(G_1)$ is WAP and
$R_{(e,g_n)}f=f$ even if $g_n\to\infty$ in $G_2$.
For a direct product of noncompact connected simple Lie groups
with finite center, Veech's theorem \cite[Theorem~1.2]{V} identifies
$\WAP(G)$ with the algebra $\mathcal W^*$ of continuous functions
extending to the product of the one-point compactifications of the
factors.

\begin{cor} \label{c:SL_n}
	Let $G$ be a connected noncompact Lie group with simple Lie algebra
	and finite center (e.g., $\SL_n(\R)$, $n\geq2$). Then
	\[
	 \SUC(G)=\{f\in\UC(G): L_xf-f\in C_0(G)\ \text{for every }x\in G\}.
	\]
	Moreover,
	\[
	\begin{aligned}
	 \WAP(G)&=C_0(G)+\R\ch\\
	 &\subsetneqq\Asp(G)=LE(G)=m_{\adj}(G)\\
	 &={\adj}(G)=\SUC(G)\subsetneqq\UC(G).
	\end{aligned}
	\]
	The universal WAP compactification is the one-point compactification
	$G_\infty$. Every point of $G^{\SUC}\setminus G$ is fixed under
	the left action of $G$, and this remainder maps continuously onto
	$[-1,1]$. In particular, every nonempty compact SUC $G$-system
	has a fixed point.
\end{cor}
\begin{proof}[Proof sketch]
	Here $g_n\to_s\infty$ iff $g_n\to\infty$, since $Z(G)$ is finite.
	For $f\in\SUC(G)$ the compactum $X_f$ is metrizable by restriction
	to a countable dense subset of $G$, since all its members are
	continuous. If $L_xf-f\notin C_0(G)$, take $g_n\to\infty$ with
	$|f(xg_n)-f(g_n)|\geq\eps>0$. A pointwise convergent subsequence
	of $(R_{g_n}f)$ contradicts Theorem~\ref{t:veech}.

	Conversely, suppose $f\in\UC(G)$ and $L_xf-f\in C_0(G)$ for all $x$.
	If $R_{g_i}f\to h$ pointwise, pass to a subnet with $g_i$ convergent
	in $G_\infty$. A finite limit gives a translate of $f$, while for
	$g_i\to\infty$ we have $h(x)-h(e)=\lim_i(f(xg_i)-f(g_i))=0$.
	Hence $X_f\subseteq Gf\cup\R\ch\subseteq\UC(G)$ and
	$f\in\SUC(G)$ by Theorem~\ref{p:X_fin}.

	Thus $X_f$ is norm separable, since $g\mapsto R_gf$ is norm
continuous and $G$ is separable. Since the sets
$\{(x,y):\|x-y\|_\infty\leq\eps\}$ are pointwise closed,
Lemma~\ref{l:unif-lind-fr} gives norm fragmentation. Thus $f\in\Asp(G)$
	by Theorem~\ref{r:hierarchy}. Apply Theorem~\ref{l:inclusions}(2)
	to get all the intermediate equalities.
	The WAP assertion follows from \cite[Theorem~1.2]{V}.

	For the strict inclusions take
	$\ell(g)=\log\max\{\|\operatorname{Ad}(g)\|,
	\|\operatorname{Ad}(g^{-1})\|\}$. This continuous symmetric
subadditive length is proper. Indeed, $\operatorname{Ad}$ is a finite
covering of $\operatorname{Aut}(\mathfrak g)^\circ$ (all derivations
are inner), and bounding both an operator and its inverse gives
relatively compact sets in $\mathrm{GL}(\mathfrak g)$.
Take a nonzero element $H$ of the
	noncompact part of a Cartan decomposition of $\mathfrak g$.
	For the Cartan inner product $\operatorname{ad}H$ is self-adjoint.
	Rescaling $H$ to have $\|\operatorname{ad}H\|=1$ gives
	$\ell(a_t)=|t|$ for $a_t=\exp(tH)$. Both
	\[
	 f(g)=\cos(\log(1+\ell(g))),\qquad F(g)=\cos(\ell(g))
	\]
	belong to $\UC(G)$ since multiplication by $x$ on either side
	changes $\ell$ by at most $\ell(x)$. For fixed $x$ and
	$\ell(g)>\ell(x)$,
	\[
	 |f(xg)-f(g)|\leq\frac{\ell(x)}{1+\ell(g)-\ell(x)}.
	\]
	Thus $f\in\SUC(G)$, and $f(a_t)$ has every value in $[-1,1]$
	as a cluster value at infinity, so $f\notin\WAP(G)$. Since
	$F(a_\pi a_{2\pi n})-F(a_{2\pi n})=-2$, we have $F\notin\SUC(G)$.

	Since $C_0(G)\subseteq\SUC(G)$, $G$ is open in $G^{\SUC}$ and
	every $C_0$-function vanishes on the remainder. Thus $L_xu-u$
	vanishes there for every $u\in\SUC(G)$ and $x\in G$. The extensions
	of these $u$ separate points, so $xp=p$ for every point $p$ of
	the remainder. The extension of $f$ maps it onto $[-1,1]$ by the
	cluster values above. Finally, every orbit closure in a compact
	SUC system is a factor of $G^{\SUC}$, hence contains a fixed point.
\end{proof}

\noindent\emph{A correction to \cite[Corollary~7.15]{GM-NewAlg08}.}
The constant in Theorem~\ref{t:veech} may depend on the sequence.
For $G=\SL_2(\R)$ take $\ell(g)=\log\|g\|$ for the Euclidean operator
norm. The singular values are reciprocal, so $\ell$ is symmetric,
and its sublevel sets are compact. With $a_t=\operatorname{diag}(e^t,e^{-t})$
we again have $\ell(a_t)=|t|$. Thus the preceding estimate gives
$f(g)=\cos(\log(1+\log\|g\|))\in\SUC(G)$. Put
$t_n=e^{2\pi n}-1$ and $s_m=e^{(2m+1)\pi}-1$. Since
$f(a_{t_n}a_{s_m})=\cos(\log(1+t_n+s_m))$, we get
\[
 \lim_n\lim_m f(a_{t_n}a_{s_m})=-1,\qquad
 \lim_m\lim_n f(a_{t_n}a_{s_m})=1.
\]
Thus $f$ fails the double limit property (Definition~\ref{d:WAP}).
In fact $X_f=Gf\cup\{c\ch:-1\leq c\leq1\}$, since for
$r_n=e^{2\pi n+\alpha}-1$, $0\leq\alpha\leq\pi$, we have
$R_{a_{r_n}}f\to(\cos\alpha)\ch$ pointwise. The function
$F(g)=\cos(\log\|g\|)$ of Example~\ref{r:inclusions}(5) lies in
$\UC(G)\setminus\SUC(G)$ by the same test with $a_\pi$ as above.
The SUC-extreme amenability of $\SL_n(\R)$ asserted in
\cite[Example~11.4]{GM-NewAlg08} follows from the fixed point
assertion of Corollary~\ref{c:SL_n}.

\subsection{The group $H_+[0,1]$}
\label{s:prop}

Let $I=[0,1]$. The compact-open topology on the group $G:=H_+[0,1]$
of all orientation preserving homeomorphisms of $I$ is the topology
of uniform convergence. The group is Polish. Indeed,
\[
 d(g,h)=\|g-h\|_\infty+\|g^{-1}-h^{-1}\|_\infty
\]
is a compatible complete metric, since the two uniform limits of a
Cauchy sequence and its inverses are mutually inverse. Piecewise
linear homeomorphisms with rational vertices form a countable dense
subset. We recall some properties of this group.

\begin{enumerate}
\item\label{r:H}
	$G$ is topologically simple.
	\item
	$G$ is not Weil-complete. Its right uniformity $\mathcal R$ is
	induced by $d_R(g,h)=\|g-h\|_\infty$, and the completion consists
	of all continuous nondecreasing surjections $I\to I$ with the
	uniformity of uniform convergence (cf.~\cite[p.~191]{RD}).
	Indeed, a uniform limit is nondecreasing and fixes the endpoints.
	Conversely, for each such continuous map $u$,
	$(1-\eps)u+\eps e\in G$ for $0<\eps<1$ and converges uniformly
	to $u$ as $\eps\to0$, even if $u$ is not injective.
	\item\label{it:interval-Roelcke}
	$G$ is \emph{Roelcke precompact} (that is the Roelcke uniformity
	$\mathcal{L} \wedge \mathcal{R}$ on $G$ is precompact) \cite{RD}.
	\item\label{it:interval-curves}
	The completion of $(G,\mathcal L\wedge\mathcal R)$ consists
	of the monotone curves joining $(0,0)$ and $(1,1)$ in $I^2$
	(Uspenskij \cite[\S5]{U01}, \cite[Example~4.4]{Usp-comp}).
	See Lemma~\ref{l:uspCurv} below for (\ref{it:interval-Roelcke}) and (\ref{it:interval-curves}).
	\item\label{it:interval-WAP}
	Every weakly almost periodic function on $G$ is constant and every
	strongly continuous representation $G\to\Is(V)$ on a reflexive
	Banach space $V$ is trivial \cite[Main Theorem~3.1]{Me-Rup01}.
	\item
	$G$ is {\it extremely amenable}, i.e., every nonempty compact
	Hausdorff $G$-space has a fixed point
	(Pestov \cite[Theorem~6.2(i)]{Pest-old}).
\end{enumerate}

For (\ref{r:H}), let $N$ be a nontrivial closed normal subgroup and
$e\neq f\in N$. Choose an open interval $J$ with closure in $(0,1)$
such that $\overline J$ and $f(\overline J)$ are disjoint. For $h\in G$
supported in $J$ we have $hfh^{-1}f^{-1}=h(fh^{-1}f^{-1})\in N$.
Choose piecewise linear $k_n\in G$ fixing $J$ pointwise and shrinking
$f(\overline J)$ to intervals of length tending to zero. Conjugating
the commutator by $k_n$ leaves the first factor $h$ unchanged and
the second tends uniformly to $e$, since it is supported in
$k_n(f(\overline J))$. Hence $h\in N$. By conjugation $N$ contains
all homeomorphisms supported in compact subintervals of $(0,1)$.
These are dense, as is seen by modifying a homeomorphism near the
endpoints to agree with $e$ there and interpolating linearly.

We will show that $H_+[0,1]$ is SUC-trivial and hence also
${\mathcal Asp}$-trivial. This strengthens (\ref{it:interval-WAP}) above.

\begin{defin} \label{d:SUC-proximal}
	Let $G$ be any topological group and $X$ a $G$-space.
	We say that $a,b\in X$ are
	\emph{SUC-proximal} if there exist $x_0\in X$ and nets $(s_i)$
	and $(g_i)$ in $G$ such that
	\[
	 s_i\to e,\qquad g_ix_0\to a,\qquad g_is_ix_0\to b.
	\]
\end{defin}

\begin{lem} \label{qle-proximal}
	If the points $a$ and $b$ are SUC-proximal in a $G$-space $X$ then
	$a \stackrel{SUC} {\sim} b$.
\end{lem}
\begin{proof}
	For $f\in\SUC(X)$ and the nets in the definition,
	Lemma~\ref{l:SUC}(4) gives
	\[
	 |f(b)-f(a)|=\lim_i|f(g_is_ix_0)-f(g_ix_0)|=0.
	\]
	Thus no SUC function separates $a$ and $b$.
\end{proof}

\begin{thm} \label{interval} \cite[Theorem~8.3]{GM-NewAlg08}
	Let $G = H_+[0,1]$ be the topological group of
	orientation-preserving homeomorphisms of $[0,1]$ endowed with the
	compact-open topology. Then $G$ is SUC-trivial.
\end{thm}
\begin{proof}
	Let $j\colon G\to G^{\SUC}$ and $i\colon G\to G^{\UC}$ be the
	$G$-compactifications induced by $\SUC(G)\subseteq\UC(G)$.
	By Lemma~\ref{l:diag}, $i$ is proper. We have the commutative
	diagram of $G$-maps with $\pi$ onto
	\begin{equation*}
		\xymatrix { G \ar[dr]_{j} \ar[r]^{i} & G^{\UC}
			\ar[d]^{\pi} \\
			& G^{\SUC} }
	\end{equation*}

	We use the following description of the Roelcke completion.

	\begin{lem}\label{l:uspCurv}
		\emph{(Uspenskij \cite[\S5]{U01}, \cite[Example~4.4]{Usp-comp})}
		Let $\Omega$ consist of all compact connected subsets $\omega$
		of $I^2$ containing $(0,0)$ and $(1,1)$ and satisfying
		\[
		 (x,y),(x',y')\in\omega,\quad x<x'\quad\Longrightarrow\quad y\leq y'.
		\]
		Equip $\Omega$ with the Hausdorff metric $d_H$ for the maximum
		metric on $I^2$. Then $G^{\UC}$ is isomorphic to $\Omega$,
		with $i(g)=\Gamma_g$ the graph of $g$. Each vertical section
		$\omega(t)=\{y:(t,y)\in\omega\}$ is a nonempty closed interval,
		possibly a singleton, and $(g\omega)(t)=g(\omega(t))$.
	\end{lem}
	\begin{proof}
		The defining conditions are closed under Hausdorff limits,
		so $\Omega$ is compact in the hyperspace of nonempty compact
		subsets of $I^2$. On each $\omega$ the map $(x,y)\mapsto x+y$
		is onto $[0,2]$ by connectedness and one-to-one by monotonicity.
		Write its inverse as $s\mapsto(x_\omega(s),y_\omega(s))$.
		Both coordinates are nondecreasing and $1$-Lipschitz, since
		their sum is $s$. This also proves the assertion on sections.
		Replacing each coordinate $v(s)$ by $(1-\eps)v(s)+\eps s/2$,
		$0<\eps<1$, gives two increasing homeomorphisms
		$x_\eps,y_\eps\colon[0,2]\to I$. The graphs of
		$y_\eps\circ x_\eps^{-1}$ converge to $\omega$.

		Write $x_g,y_g$ for the coordinates of $\Gamma_g$.
		If $d_H(\Gamma_g,\Gamma_h)<\delta$, corresponding points
		within $\delta$ have parameters differing by at most $2\delta$.
		Thus $\|x_g-x_h\|_\infty,\|y_g-y_h\|_\infty\leq3\delta$.
		Put $a=y_h\circ y_g^{-1}$, $b=x_h\circ x_g^{-1}$. Then
		$h=agb^{-1}$ and $\|a-e\|_\infty,\|b-e\|_\infty\leq3\delta$.
		Conversely, for $h=agb^{-1}$ the map
		$(t,g(t))\mapsto(b(t),a(g(t)))$ takes $\Gamma_g$ onto
		$\Gamma_h$ and moves points by at most
		$\max\{\|a-e\|_\infty,\|b-e\|_\infty\}$. Hence the graphs
		induce exactly the Roelcke uniformity. Its compact completion
		is therefore $G^{\UC}$. Left translation of graphs acts on
		the second coordinate and extends to the indicated action.
	\end{proof}

The curve $\ga_1=(I\times\{0\})\cup(\{1\}\times I)$ is fixed
by $G$. Put $\theta=\pi(\ga_1)$.
	It suffices to show that $j(e)=\theta$, since $Gj(e)$ is dense
	in $G^{\SUC}$. By Lemma~\ref{qle-proximal}, SUC-proximal points
	of $\Omega$ have the same image under $\pi$. Indeed, every
	continuous function on $G^{\SUC}$ pulls back to a SUC function
	on $\Omega$ by Lemma~\ref{p:qLE}(2).

	We now use a finite chain of SUC-proximal pairs. Let $z\in\Omega$
	be a zig-zag curve consisting of successive horizontal pieces at
	levels $0=y_0<y_1<\cdots<y_k<1$, joined by vertical segments,
	with a final vertical segment at $1$. Suppose $k\geq1$. Let $z'$
	be obtained by lowering $y_1$ to $0$, keeping the other levels
	and the abscissae of the vertical segments unchanged.

	Choose $0<\delta_n<y_1/3$ with $\delta_n\to0$. Let $s_n\in G$
	send $y_1$ to $y_1-\delta_n$ and fix all the other levels.
	Let $g_n\in G$ fix all the levels, including $y_1$, and send
	$y_1-\delta_n$ to $\delta_n$. Interpolate linearly between
	the prescribed points, including the endpoints. Then $s_n\to e$
	uniformly and $g_nz=z$, since $g_n$ maps each intervening
	vertical segment onto itself. In $g_ns_nz$ the level $y_1$
	is replaced by $\delta_n$, so $g_ns_nz\to z'$. Hence $z,z'$
	are SUC-proximal and $\pi(z)=\pi(z')$.

	After merging the two adjacent horizontal pieces at height zero,
	there is one fewer positive horizontal level. Repeating this
	step we reach $\ga_1$. Thus $\pi(z)=\theta$. Here we use
	transitivity of equality of the images under $\pi$ (denoted
	by $\overset{\pi}{\sim}$ in the figure).

	\begin{figure}[ht]
		\begin{center}
			\scalebox{0.3}{\includegraphics{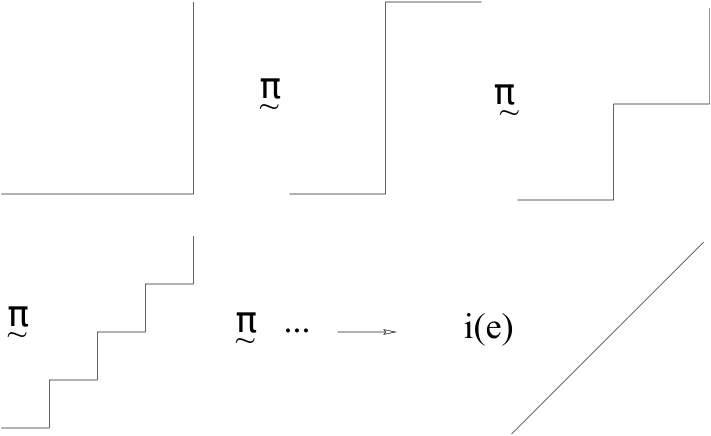}}
		\end{center}
	\end{figure}

	Finally, for $n\geq1$ take the zig-zag curve $z_n$ with horizontal
	segments $[k/n,(k+1)/n]\times\{k/n\}$, $0\leq k<n$, joined by
	vertical segments and completed at $1$ by the vertical segment
	from $(1,(n-1)/n)$ to $(1,1)$. Then $d_H(z_n,i(e))\leq1/n$,
	since $i(e)$ is the diagonal. Hence
	\[
	 j(e)=\pi(i(e))=\lim_n\pi(z_n)=\theta.
	\]
	Thus $G^{\SUC}$ is a singleton, as required.
\end{proof}

As a corollary we obtain the following result of \cite[Theorem~10.3(3)]{GM-NewAlg08}.
The reflexive case was proved in \cite{Me-Rup01}.

\begin{thm} \label{t:Asp-triv}
	Every strongly continuous representation $h \colon H_+[0,1] \rightarrow \Is(V)$ on an Asplund (and hence also on a reflexive)  space $V$ is trivial.
\end{thm}
\begin{proof}
By Theorem~\ref{t:dual} the co-representation $g\mapsto h(g^{-1})$
is adjoint continuous. Its coefficients belong to $\SUC(H_+[0,1])$
by Corollary~\ref{c:adjisSUC}, hence are constant by
Theorem~\ref{interval}. Since $V^*$ separates points, $h$ is trivial.
\end{proof}

\sk
\section{Matrix coefficient characterization of SUC and LE}
\label{s:mat-SUC}

\begin{defn} \label{d:mat}
	Let $h\colon  G \to \Is(V)$ be a co-representation of $G$ on a normed
	space $V$ and let
	$$
	V \times G \to V, \ \ (v,g)
	\mapsto vg:=h(g)(v)
	$$
	be the corresponding right action. For a pair of vectors $v \in V$
	and $\psi \in V^*$ the associated \emph{matrix coefficient} is
	defined by
	$$
	m_{v, \psi}\colon  G \to \R, \hskip 0.3cm g \mapsto \psi(vg)=\langle vg,
	\psi \rangle = \langle v, g \psi \rangle.
	$$

	If $h\colon  G \to \Is(V)$ is a representation then the matrix
	coefficient $m_{v,\psi}$ is defined similarly by
	$$
	m_{v, \psi}\colon  G \to \R, \hskip 0.3cm g \mapsto \psi(gv)=\langle gv,
	\psi \rangle = \langle v, \psi g \rangle.
	$$
\end{defn}

For example, the matrix coefficients of a strongly continuous
orthogonal representation (or co-representation) on a real Hilbert
space $H$ are \emph{Fourier--Stieltjes functions}. Under the Riesz
identification of $H$ with $H^*$ the diagonal coefficients $m_{v,v}$
are \emph{positive definite}.

For a co-representation $h\colon G\to\Is(V)$ we say that $v\in V$
is \emph{$G$-continuous} if its orbit map $g\mapsto vg$ is norm
continuous. Similarly, $\psi\in V^*$ is \emph{$G$-continuous} if
$g\mapsto g\psi$ is norm continuous. In the following lemma we need
no continuity assumption on $h$ (cf.~Lemma~\ref{introversion}(3)).

\begin{lem} \label{l:mat}
	Let $h\colon G\to\Is(V)$ be a co-representation of a topological
	group $G$ on a normed space $V$. If $\psi\in V^*$ (respectively,
	$v\in V$) is $G$-continuous, then $m_{v,\psi}$ is left
	(respectively, right) uniformly continuous on $G$.
	Hence if both vectors are $G$-continuous then $m_{v,\psi}\in\UC(G)$.
\end{lem}
\begin{proof}
	For every $g,u\in G$ we have
	\begin{align*}
	 |m_{v,\psi}(gu)-m_{v,\psi}(g)|
	 &=|\lan vg,u\psi-\psi\ran|\leq\|v\|\|u\psi-\psi\|,\\
	 |m_{v,\psi}(ug)-m_{v,\psi}(g)|
	 &=|\lan vu-v,g\psi\ran|\leq\|\psi\|\|vu-v\|.
	\end{align*}
\end{proof}

The following characterizations give a matrix coefficient
interpretation of the hierarchy in Theorem~\ref{l:inclusions}(2).

\begin{thm} \label{t:matrix}
	Let $G$ be a topological group and $f \in C(G)$. \ben
	\item
	$f \in \RUC(G)$ iff $f=m_{v,\psi}$ for some continuous
	co-representation $h\colon  G \to \Is(V)$, where $V \in Ban$.
	\item
	$f \in \UC(G)$ iff $f=m_{v,\psi}$ for some co-representation where
	$v$ and $\psi$ are both $G$-continuous iff $f=m_{v,\psi}$ for some
	continuous co-representation where $\psi$ is $G$-continuous.
	\item
	$f \in \SUC(G)$ iff $f =m_{v,\psi}$ for some continuous
	co-representation $h\colon  G \to \Is(V)$, where $\varphi$ is norm
	$G$-continuous in $V^*$ for every $\varphi$ from the weak star
	closure $cl_{w^*}(G\psi)$.
	\item
	$f\in{\adj}(G)$ iff $f$ is a uniform limit of polynomials in
	matrix coefficients of adjoint continuous co-representations.
	In other words,
	\[
	 {\adj}(G)=\lan m_{\adj}(G)\ran
	\]
	(see Proposition~\ref{p:adj-algebra} below).
	\item $f \in LE(G)$ iff $f =m_{v,\psi}$ for
	some continuous co-representation $h\colon  G \to \Is(V)$, where weak
	star and norm topologies coincide on each orbit $G\varphi$ where
	$\varphi$ belongs to the weak star closure $Y:=cl_{w^*}(G\psi)$
	(see Theorem~\ref{t:LEmat}).
	\item
	$f \in \Asp(G)$ iff $f$ is a matrix coefficient of some continuous
	Asplund co-representation of $G$.
	\item
	$f \in \WAP(G)$ iff $f$ is a matrix coefficient of some continuous
	reflexive
	co-representation (or, representation)
	of $G$.
	\een
\end{thm}
\begin{proof}
	For (1) apply Theorem~\ref{Tel2}. Given $f\in\RUC(G)$, take
	$V=\RUC(G)$ with the regular right action $(wg)(t)=w(gt)$.
	Then $v=f$ and $\psi=\delta_e$ give $m_{v,\psi}=f$.

	For (2) let $f\in\UC(G)$.
	By Theorem~\ref{t:UC-birep} below (see \cite[Theorem~5.10]{Me-allmin08})
	we have $f(g)=\omega(vg,w)$
	for a continuous co-birepresentation of $G$ in a continuous
	bilinear map $\omega\colon V\times W\to\R$ on Banach spaces.
	The bounded linear map $J\colon W\to V^*$, $Jw=\omega(\cdot,w)$,
	satisfies $J(gw)=gJw$. Thus $\psi=Jw$ is norm $G$-continuous
	and $f=m_{v,\psi}$. The converse in both formulations follows
from Lemma~\ref{l:mat}.

	For (3), (4) and (5) see Theorem~\ref{t:matSUC},
	Proposition~\ref{p:adj-algebra} and Theorem~\ref{t:LEmat},
	respectively. For (6) and (7) apply Theorem~\ref{t:matTame}(i),(ii)
	and Theorem~\ref{forasplf}. In (7) a co-representation on $V$
	gives a representation on $V^*$ with the same coefficient,
	since $\lan vg,\psi\ran=\lan v,g\psi\ran$. In the other direction
	use $\lan gv,\psi\ran=\lan v,\psi g\ran$. Here we identify $v$
	with its canonical image in $V^{**}$. In both cases $V^*$ is
	reflexive and the dual action is norm continuous by
	Theorem~\ref{t:dual}, passing between left and right actions
	by inversion as in Definition~\ref{d:dual}
	(see also Remark~\ref{r:mat}(2) and Proposition~\ref{mat-qLE}).
\end{proof}

\begin{defn} \label{d:small} \
	\ben
	\item
	Let $G$ be a topological group and $G \times X \to X$ and $Y
	\times G \to Y$ be respectively left and right actions. A map
	$\langle \ ,\ \rangle\colon  Y\times X \rightarrow \R$ is
	$G$-\emph{compatible} if
	$$
	\langle y g,x\rangle=\langle y, gx\rangle \ \quad
	\forall \ \ (y,g,x) \in Y \times G \times
	X.
	$$
	\item
	We say that a subset $M \subset Y$ is \emph{SUC-small at} $x_0 \in
	X$ if for every $\eps >0$ there exists a \nbd $U$ of $e$ such that
	$$
	|\langle v, ux_0 \rangle -\langle v, x_0 \rangle |
	\leq \eps \ \ \quad \forall \
	(v,u) \in M \times U.$$
	If $M$ is SUC-small at every $x \in X$
	then we say that $M$ is \emph{SUC-small for} $X$.
	\item
	Let $h\colon G\to\Is(V)$ be a continuous co-representation on a
	normed space $V$ with dual representation $h^*\colon G\to\Is(V^*)$.
	We say that $M\subset V$ is \emph{SUC-small at} $x_0\in V^*$
	if (2) holds for the canonical $G$-compatible pairing
	$\lan\, ,\,\ran\colon V\times V^*\to\R$. For $X\subset V^*$
	we test this condition at each $x_0\in X$ in the ambient dual
	space $V^*$. The set $X$ need not be $G$-invariant. \een
\end{defn}

For instance, $B_V$ is SUC-small at $\psi\in V^*$ iff $\psi$ is
norm $G$-continuous (Lemma~\ref{l:small}(3)).

\begin{lem} \label{l:smallabs} \
	\ben
\item Let $Y_i\times X_i\to\R$ be $G$-compatible pairings and
$\g_1\colon X_1\to X_2$, $\g_2\colon Y_2\to Y_1$ be $G$-maps
with $\lan y,\g_1(x)\ran=\lan\g_2(y),x\ran$. Then $M\subseteq Y_2$
is SUC-small at $\g_1(x)$ iff $\g_2(M)$ is SUC-small at $x$.
\item For $f\in\SUC(X)$ on a $G$-space $X$,
\bit
\item[(a)] $fG$ is SUC-small for $X$ under evaluation.
\item[(b)] $F_eG\subset C(X_f)$ is SUC-small for
$\{\delta_x:x\in X_f\}\subset C(X_f)^*$.
\eit
	\een
\end{lem}
\begin{proof}
(1) Use $\lan y,u\g_1(x)\ran=\lan\g_2(y),ux\ran$ for $y\in M$.
For (2)(a) apply Lemma~\ref{l:SUC}(4). For (b) apply (a) to
$F_e$ on the SUC system $X_f$ (Theorem~\ref{p:X_fin}), using
$\lan F_eg,\delta_x\ran=F_e(gx)$.
\end{proof}

\begin{lem} \label{l:small}
	Let $h\colon  G \to \Is(V)$ be a continuous co-representation.
	\ben
	\item
	For every  subset $X$ of $V^*$ the family of $\SUC$--small sets for
	$X$ in $V$ is closed under taking subsets, norm closures, finite
	linear combinations,
	finite unions
	and convex hulls.
	\item
	If $M_n \subset V$ is $\SUC$--small at $x_0 \in V^*$ for every $n \in
	\N$ then so is the set $\bigcap_{n \in \N} (M_n + \delta_n B_V)$
	for every positive decreasing sequence $\delta_n \to 0$.
	\item  For every $\psi \in V^*$ the following are
	equivalent:
	\bit
	\item [(i)]
	The orbit map $\widetilde{\psi}\colon  G \to V^*$ is norm continuous.
	\item [(ii)]
	$\mathcal B=\{\check v:v\in B_V\}$ is SUC-small at $\psi$,
	where $\check v(x)=\lan v,x\ran$ for $x\in V^*$. \eit
	\een
\end{lem}
\begin{proof}
(1) For fixed $u\in G$, $v\mapsto\lan v,ux-x\ran$ is a
continuous linear functional. Common bounds pass to subsets,
closures and convex hulls. For finite unions and linear combinations
intersect the neighborhoods and use the triangle inequality.

(2) For $w\in M_n+\delta_n B_V$ we have
$|\lan w,ux_0-x_0\ran|\leq\sup_{m\in M_n}|\lan m,ux_0-x_0\ran|
+2\delta_n\|x_0\|$. Choose first $n$ and then a neighborhood of $e$.

(3) Use $\|u\psi-\psi\|=\sup_{v\in B_V}|\check v(u\psi)-\check v(\psi)|$
and the fact that the dual action is isometric.
\end{proof}

\medskip
\nt\textbf{One interpolation estimate.}
For $f\in\RUC(X)$ on a $G$-space $X$ put $E=C(X_f)$, $F=F_e$
and $M={\co}(FG\cup(-FG))$. The natural co-representation on $E$,
$(wg)(x)=w(gx)$, is isometric and strongly continuous.
Apply the construction of \cite{DFJP,Fa} in the proof of
Lemma~\ref{l:DFJP} to $FG$. We use only the part valid for
every bounded family. By \eqref{F0} we obtain a Banach space $V$
and a continuous linear injection $j\colon V\to E$ such that
$j^*(E^*)$ is norm dense in $V^*$ and
\[
 M\subseteq j(B_V)\subseteq 2^nM+2^{-n}B_E\qquad(n\geq1).
\]
Since $M$ is $G$-invariant, each of the equivalent norms
$\|\cdot\|_n$ used there is $G$-invariant. The induced
co-representation on $V$ is strongly continuous. Indeed, for $w\in V$,
$\|wu-w\|_n\to0$ as $u\to e$ for each $n$, and
$\sum_{n>k}\|wu-w\|_n^2\leq4\sum_{n>k}\|w\|_n^2$.

For $\lambda\in E^*$ put $q_\lambda(g)=\lambda(Fg)$.
Taking suprema of $|(\lambda-\nu)(w)|$ over $w$ in the three
sets above gives
\begin{equation}\label{eq:SUC-interpolation}
 \|q_\lambda-q_\nu\|_\infty
 \leq\|j^*\lambda-j^*\nu\|
 \leq 2^n\|q_\lambda-q_\nu\|_\infty+2^{-n}\|\lambda-\nu\|.
\end{equation}
Indeed, the supremum on $M$ equals that on $FG$.
In particular, $q_{\delta_x}=x$ since $(Fg)(x)=x(g)$.
Thus $\a\colon X_f\to V^*$, $\a(x)=j^*\delta_x$, is an equivariant
weak star embedding. It is continuous by construction and injective
by the first inequality. Moreover, $\a(X_f)$ separates points of
$V$ since $j$ is injective. As $\|\delta_x-\delta_y\|\leq2$,
\eqref{eq:SUC-interpolation} also identifies the two norm
uniformities on $X_f$ and $\a(X_f)$ (compare
Exercise~\ref{ex:DFJP-distance}).

For $X=G$ take $z=f_\sharp(e)$, $v=j^{-1}(F)$ and $\psi=\a(z)$.
Then
\begin{equation}\label{eq:SUC-cyclic}
 \overline{G\psi}^{\,w^*}=\a(X_f),\qquad
 \lan vg,\psi\ran=(Fg)(z)=f(g).
\end{equation}
We will use this same co-representation several times.

\begin{thm} \label{t:matSUC}
	Let $G$ be a topological group and $f\in C(G)$. The following
	conditions are equivalent:
	\ben
	\item
	$f \in \SUC(G)$.
	\item
	$f =m_{v,\psi}$ for some continuous Banach co-representation $h\colon  G
	\to \Is(V)$,
	$v\in V$ and $\psi \in V^*$,
	with the property that
	$\varphi$ is norm $G$-continuous
	for every $\varphi \in cl_{w^*}(G\psi)$. %
	\een

	Moreover, one can assume in \emph{(2)} that $cl_{w^*}(G\psi)$
	separates points of $V$.
\end{thm}

\begin{proof}
	(2) $\Longrightarrow$ (1).
	Put $X=cl_{w^*}(G\psi)\subseteq\|\psi\|B_{V^*}$. This is a
	weak star compact $G$-system. Indeed, if $g_i\to g$ in $G$ and
	$x_i\to x$ in $X$, then for every $w\in V$,
	\[
	 |\lan w,g_ix_i-gx\ran|\leq\|\psi\|\|wg_i-wg\|
	 +|\lan wg,x_i-x\ran|\longrightarrow0.
	\]
	Thus the action is jointly continuous. Fix $x\in X$. For
	$w\in V$ and $g,u\in G$ we have
	\[
	 |\check w(gux)-\check w(gx)|
	 =|\lan wg,ux-x\ran|\leq\|w\|\|ux-x\|.
	\]
	The last expression tends to zero as $u\to e$, uniformly in $g$.
	A basic entourage of $X$ involves only finitely many such
	evaluations. Intersecting the corresponding neighborhoods of $e$,
	we obtain $x\in\SUC_X$. Hence $X$ is SUC and
	$f(g)=\check v(g\psi)$ belongs to $\SUC(G)$.

(1) $\Longrightarrow$ (2). Use \eqref{eq:SUC-cyclic}. For every
$x\in X_f$ we have $x\in\UC(G)$ by Theorem~\ref{p:X_fin}.
Thus $\|ux-x\|_\infty=\sup_{g\in G}|x(gu)-x(g)|\to0$ as $u\to e$.
Equivalently, $FG$ is SUC-small at $\delta_x$.
By \eqref{eq:SUC-interpolation}, $\|u\a(x)-\a(x)\|\to0$.
This proves (2), including the separation assertion.
\end{proof}

\begin{cor} \label{c:adjisSUC}
	Every compact $G$-system in ${\mathcal Adj}$ is SUC. In particular,
	\[
	 m_{\adj}(G)\subseteq{\adj}(G)\subseteq\SUC(G).
	\]
\end{cor}
\begin{proof}
	Let $(h,\a)$ be a proper adjoint continuous representation of $X$
	on $V$. For every $x\in X$ we have
	\[
	 \|\a(gux)-\a(gx)\|=\|u\a(x)-\a(x)\|\longrightarrow0
	 \qquad (u\to e)
	\]
	uniformly in $g\in G$. The weak star uniformity on $\a(X)$ is
	coarser than the norm uniformity and induces the unique compatible
	uniformity on $X$. Thus $x\in\SUC_X$. Now use
	Definition~\ref{d:adj} and Proposition~\ref{mat-qLE}.
\end{proof}

Next we show how one can characterize $LE(G)$ in terms of matrix
coefficients.

\begin{thm} \label{t:LEmat}
Let $G$ be a topological group and $f\in C(G)$. The following
conditions are equivalent.
	\ben
	\item
	$f \in LE(G)$.
	\item
	$f =m_{v,\psi}$ for some continuous co-representation $h\colon  G \to
	\Is(V)$,
	$v\in V$ and $\psi \in V^*$, for a Banach space $V$,
	with the property that the weak $^*$ and the norm
	topologies coincide on the orbit $G\varphi$ of every $\varphi$ in
	the weak $^*$ closure $Y:=cl_{w^*}(G\psi)$.
	\een

	Moreover, one can assume in (2) that $Y$ separates points of $V$.
\end{thm}

\begin{proof}
(1) $\Longrightarrow$ (2). By Theorem~\ref{l:LEand}, the pointwise
and norm topologies agree on every orbit in $X_f$. Under the
embedding $\a$ of \eqref{eq:SUC-cyclic} these topologies correspond
to the weak star and norm topologies, respectively, by
\eqref{eq:SUC-interpolation}. This gives all the assertions in (2).

(2) $\Longrightarrow$ (1). As in Theorem~\ref{t:matSUC}, $Y$ is a
compact $G$-system. If $\varphi_i\to\varphi$ weak star in
$G\varphi$, then for every $w\in V$,
\[
 \sup_{g\in G}|\lan w,g\varphi_i-g\varphi\ran|
 \leq\|w\|\|\varphi_i-\varphi\|\longrightarrow0.
\]
Thus $\varphi$ is a point of equicontinuity on $G\varphi$ and
hence on its closure by Lemma~\ref{l:LE}(1). So $Y$ is LE and
$f(g)=\lan v,g\psi\ran$ comes from $Y$.
\end{proof}

\medskip
\nt\textbf{LE-small sets.}
We record the corresponding notion of smallness for LE and
clarify a subtlety concerning subsets.

	\begin{defn}\label{dd:small}
For a $G$-compatible pairing $Y\times X\to\R$ and
$\emptyset\ne M\subseteq Y$, put $j(x)=(\lan m,x\ran)_{m\in M}$.
\ben
\item A subset $A\subseteq X$ is \emph{$M$-light} if pointwise and
uniform convergence induce the same topology on $j(A)\subseteq\R^M$.
\item $M$ is \emph{LE-small at} $x$ if $Gx$ is $M$-light.
\item $M$ is \emph{LE-small for} $X$ if this holds at each $x\in X$.
\een
	\end{defn}

	\begin{lem} \label{l:LEsmallnessabs} \
\ben
\item Under the assumptions of Lemma~\ref{l:smallabs}(1),
$\emptyset\ne M\subseteq Y_2$ is LE-small at $\g_1(x)$ iff
$\g_2(M)$ is LE-small at $x$.
\item If $f\in LE(X)$, then $F_eG$ is LE-small for
$\{\delta_x:x\in X_f\}\subset C(X_f)^*$.
\een
	\end{lem}
	\begin{proof}
(1) Since $\lan m,g\g_1(x)\ran=\lan\g_2(m),gx\ran$, the two
orbit images differ only by repeated coordinates. Repetition
preserves both topologies.

(2) Use $(F_eg)(x)=x(g)$ and Theorem~\ref{l:LEand}(3).
	\end{proof}

For $M\subseteq V$ put $\rho_M(x,y)=\sup_{v\in M}|\lan v,x-y\ran|$
on $V^*$, allowing the value $+\infty$. Thus $M$ is LE-small at
$x_0$ iff pointwise convergence on $M$ of a net $x_i\to x$
in $Gx_0$ implies $\rho_M(x_i,x)\to0$.

\begin{lem} \label{l:LEsmallness}
	Let $h\colon G\to\Is(V)$ be a continuous co-representation.
	\bit
	\item [(a)]
	For every $X\subseteq V^*$ the family of LE-small sets for $X$
	in $V$ is closed under norm closures, scalar multiples, finite
	unions, convex hulls and absolutely convex hulls. Finite linear
	combinations of LE-small sets containing zero are LE-small.
	Moreover, if $M$ is LE-small for $X$ and
	\[
	 \emptyset\ne D\subseteq M\subseteq
	 \overline{{\spann}\,D}^{\,\|\cdot\|},
	\]
	then $D$ is LE-small for $X$.
	\item [(b)]
	Let $M$ be LE-small at $x_0\in V^*$. If
	\[
	 M\subseteq D\subseteq
	 \bigcap_{n\in\N}(c_nM+\delta_n B_V),
	 \qquad c_n>0,\quad \delta_n>0,\quad \delta_n\to0,
	\]
	then $D$ is LE-small at $x_0$.
	\item [(c)]
	For $X\subseteq V^*$ the following conditions are equivalent.
	\bit
	\item [(i)]
	The weak star and norm topologies agree on every orbit $Gx$,
	$x\in X$.
	\item [(ii)]
	The family $\mathcal B=\{\check v:v\in B_V\}$, where
	$\check v(x)=\langle v,x\rangle$, is LE-small for $X$.
	\eit
	\eit
\end{lem}
\begin{proof}
(a) Fix $x_0\in X$. Norm closure and the two hulls preserve
$\rho_M$ and retain all the coordinates of $M$. Scalar multiples
are immediate and finite unions give finite maxima.
For $D=\sum_k a_kM_k$ with $0\in M_k$, pointwise convergence
on $D$ implies pointwise convergence on each $a_kM_k\subseteq D$,
and $\rho_D\leq\sum_k\rho_{a_kM_k}$. Finally, on the bounded
orbit $Gx_0$, pointwise convergence on $D$ implies pointwise
convergence on its closed linear span by approximation.
For $D\subseteq M\subseteq\overline{\spann\,D}$ use
$\rho_D\leq\rho_M$.

(b) If $x_i\to x$ pointwise on $D$ in $Gx_0$, then
$\rho_M(x_i,x)\to0$ since $M\subseteq D$. Now use
$\rho_D(x_i,x)\leq c_n\rho_M(x_i,x)+2\delta_n\|x_0\|$,
choosing first $n$ and then $i$.

	(c) Pointwise convergence on $B_V$ is weak star convergence
	in $V^*$ and $\rho_{B_V}(x,y)=\|x-y\|$.
\end{proof}

The inclusion $M\subseteq D$ in (b) ensures that the original
coordinates are retained. In general LE-smallness need not pass
to subsets. For example, let $\Z$ act on $V=\ell_1(\Z)$ by
$e_j k=e_{j+k}$ and put $x_m=\mathbf 1_{\{m\}}\in V^*$.
Then $\Z x_0=\{x_m:m\in\Z\}$. For $M=\{e_j:j\in\Z\}$ the pointwise
topology on the orbit is discrete, so $M$ is LE-small at $x_0$.
For $D=M\setminus\{e_0\}$ we have $x_n\to x_0$ pointwise on $D$
as $n\to\infty$, whereas $\rho_D(x_n,x_0)=1$ for every $n\geq1$.

Thus Lemma~\ref{l:LEsmallness} corrects
\cite[Lemma~9.13(a),(b)]{GM-NewAlg08}. The same example also
shows why one needs restrictions on sums and intersections.
Both $M_1=\{e_j+e_0:j\ne0\}$ and $M_2=\{-e_0\}$ are LE-small
at $x_0$. On $M_1$ the orbit restricts to the unit vectors and
the constant one function, a pointwise discrete family (use two
coordinates to isolate the latter). Yet $M_1+M_2=D$. Similarly,
each $A_n=D\cup\{(-1)^ne_0\}$ induces the discrete topology on the
orbit, whereas $\bigcap_{n\geq1}(A_n+2^{-n}B_V)=D$, by taking
even and odd indices separately and using norm closedness of
the two alternating sets.

In Theorem~\ref{t:LE-adj} below we show that the co-representation
in Theorem~\ref{t:LEmat}(2) can moreover be chosen adjoint continuous.

In \cite[Question~9.14]{GM-NewAlg08} we asked whether
${\adj}(G)=\SUC(G)$ in general, or at least for abelian groups
(in particular, for $\R$), and how ${\adj}(G)$ is related to $LE(G)$.

\begin{thm} \label{q:adj=suc} \AIproofmark[OpenAI Codex]
For every topological group $G$ we have
\[
 LE(G)\subseteq m_{\adj}(G)\subseteq{\adj}(G)\subseteq\SUC(G).
\]
All three inclusions can be proper for the same group.
If $G$ is a $k$-space or a SIN group, then
$m_{\adj}(G)={\adj}(G)=\SUC(G)$. In particular, for every abelian
topological group $G$ we have ${\adj}(G)=\UC(G)$.
\end{thm}

The inclusions follow from Corollary~\ref{c:adjisSUC} and
Theorem~\ref{t:LE-adj}(1).
Theorem~\ref{t:adj-proper-SUC} gives the strict inclusions and
Corollary~\ref{c:adj-SIN} gives the equalities. In both positive
cases every SUC function is a single matrix coefficient of an
adjoint continuous co-representation.

\subsection*{Adjoint continuous co-representations and introversion}

Let $G$ be a topological group. Recall that $(L_gf)(t)=f(gt)$,
$(R_tf)(g)=f(gt)$ and $m(f,\lambda)(g)=\lambda(L_gf)$.
For $f\in\RUC(G)$ we have
\[
 X_f=cl_p\{R_tf:t\in G\},\qquad
 Q_f=\overline{\operatorname{co}}^{\,p}(X_f).
\]
In particular, $F_e(x)=x(e)$ and $(F_eg)(x)=F_e(gx)=x(g)$
for $x\in X_f$.

\begin{thm} \label{t:adj-coeff}
	\index[t]{left introverted subspace}\index[s]{$m_{\adj}(G)$}%
	For $f\in\RUC(G)$ the following conditions are equivalent.
	\ben
	\item $f\in m_{\adj}(G)$.
	\item $m(f,\lambda)\in\LUC(G)$ for every $\lambda\in\RUC(G)^*$.
	\item $m(f,\mu)\in\UC(G)$ for every $\mu\in M(\RUC(G))$.
	\item $Q_f\subseteq\UC(G)$.
	\item $f$ belongs to a left introverted linear subspace of $\UC(G)$.
	\een
	Moreover, $m_{\adj}(G)$ is the largest such subspace. It is
	uniformly closed, contains the constants and is invariant under
	both left and right translations.
\end{thm}
\begin{proof}
By Remark~\ref{r:J-intro} with $\mathcal A=\UC(G)$, conditions (4)
and (5) both mean that $f\in J(\UC(G))$. Here $Q_f$ is also
the pointwise closed convex hull of the right translates of $f$,
so (4) includes $f\in\UC(G)$.

For $\lambda\in\RUC(G)^*$ we have $m(f,\lambda)\in\RUC(G)$ since
\[
 |m(f,\lambda)(ug)-m(f,\lambda)(g)|
 \leq\|\lambda\|\|L_uf-f\|_\infty .
\]
Every such $\lambda$ is a linear combination of means
(Lemma~\ref{l:state}(3)) and $m(f,M(\RUC(G)))=Q_f$ by
Lemma~\ref{l:prop}(2). This proves (2)$\Leftrightarrow$(3)$\Leftrightarrow$(4).

(1) $\Longrightarrow$ (2). For $f=m_{v,\psi}$ put
$\varphi(w)=\lambda(m_{w,\psi})$. Then
$\|\varphi\|\leq\|\lambda\|\|\psi\|$ and
$m(f,\lambda)(g)=\lambda(m_{vg,\psi})=m_{v,\varphi}(g)$.
Apply Lemma~\ref{l:mat}.

	(4) $\Longrightarrow$ (1).
	Put $E=C(X_f)$ and $F=F_e$. For $\lambda\in E^*$ let
	\[
	 q_\lambda(g)=\lambda(Fg)=\int_{X_f}x(g)\,d\lambda(x).
	\]
	As $\lambda$ runs through $P(X_f)$, these functions fill $Q_f$.
	Indeed, the map $\lambda\mapsto q_\lambda$ is affine and weak
	star to pointwise continuous, and takes $\delta_x$ to $x$.
	Now use the weak star density of the finitely supported
	probability measures. By (4) and linearity, $q_\lambda\in\UC(G)$
	for every $\lambda\in E^*$.

Use the co-representation of \eqref{eq:SUC-cyclic}.
Since $q_{u\lambda}(g)=q_\lambda(gu)$, \eqref{eq:SUC-interpolation} gives
\[
 \|uj^*\lambda-j^*\lambda\|
 \leq 2^n\sup_{g\in G}|q_\lambda(gu)-q_\lambda(g)|
      +2^{1-n}\|\lambda\|.
\]
Choose first $n$ and then a neighborhood of $e$. Thus every
$j^*\lambda$ is norm $G$-continuous. By norm density of $j^*(E^*)$
and isometry the same holds throughout $V^*$. This proves (1).

Finally, $m_{\adj}(G)=J(\UC(G))$ gives maximality and closedness
by Remark~\ref{r:J-intro}. Right translation invariance also
follows from $R_tm_{v,\psi}=m_{v,t\psi}$.
\end{proof}

\begin{prop} \label{p:adj-algebra}
	For every topological group $G$,
	\[
	 {\adj}(G)=\lan m_{\adj}(G)\ran.
	\]
\end{prop}
\begin{proof}
	Let $f(g)=F(gx_0)$, where $X\in{\mathcal Adj}$, $x_0\in X$
	and $F\in C(X)$. For a proper adjoint continuous representation
	$(h,\a)$ of $X$ on $V$ the functions $x\mapsto\lan v,\a(x)\ran$,
	$v\in V$, separate the points of $X$. By Stone--Weierstrass the
	unital algebra they generate is dense in $C(X)$. On the orbit of
	$x_0$ these functions give the coefficients $m_{v,\a(x_0)}$.
	Hence $f\in\lan m_{\adj}(G)\ran$.

	For the converse observe that ${\mathcal Adj}$ is closed under
	compact invariant subspaces and countable products. Indeed, in
	proper adjoint continuous representations $(h_n,\a_n)$ of $X_n$
	on $V_n$ we may assume, by rescaling, that
	$\a_n(X_n)\subseteq B_{V_n^*}$. Put
	\[
	 V=\Big(\bigoplus_{n\geq1}V_n\Big)_{\ell_2},\qquad
	 \a((x_n))=(2^{-n}\a_n(x_n))_{n\geq1}\in V^*.
	\]
	The coordinatewise co-representation on $V$ and its dual on
	$V^*=(\bigoplus_{n\geq1}V_n^*)_{\ell_2}$ are strongly continuous
	by density of the finitely supported vectors and the isometry
	property. The equivariant injection $\a$ is weak star continuous
	since its range is bounded and evaluations at finitely supported
	vectors are continuous. By compactness it is an embedding.

	Now let $f$ be a uniform limit of a sequence of polynomials in
	members of $m_{\adj}(G)$. By Proposition~\ref{mat-qLE} the
	countably many coefficients involved come from pointed systems
	$(X_n,x_n)$ with $X_n\in{\mathcal Adj}$. Put
	$z=(x_n)$ and $Y=\overline{Gz}\subseteq\prod_n X_n$. All the
	polynomials come from $Y$, and the map $C(Y)\to\RUC(G)$,
	$F\mapsto(g\mapsto F(gz))$, is isometric by density of $Gz$.
	Its range is closed, so $f$ also comes from $Y\in{\mathcal Adj}$.
\end{proof}

\begin{cor} \label{c:adj-max}
	\index[t]{intro-generated algebra}\index[t]{left m-introverted algebra}%
	\index{compactification!operator}\index[s]{${\adj}(G)$}%
	For every topological group $G$ we have the following assertions.
	\ben
	\item ${\adj}(G)$ is the largest intro-generated subalgebra of
	$\UC(G)$.
	\item ${\adj}(G)$ is left m-introverted. The largest left
	m-introverted subalgebra of $\UC(G)$ is $\SUC(G)$.
	\item $G\to G^{\adj}$ is the largest operator compactification
	of $G$ dominated by the Roelcke compactification $G\to G^{\UC}$.
	\item We have the canonical $G$-factor maps
	\[
	 G^{\UC}\longrightarrow G^{\SUC}\longrightarrow
	 G^{\adj}\longrightarrow G^{LE}.
	\]
	\een
\end{cor}
\begin{proof}
	(1) By Definition~\ref{d:intro-gen} an intro-generated subalgebra
	of $\UC(G)$ is generated by an introverted subspace contained
	in $\UC(G)$. Apply Theorem~\ref{t:adj-coeff} and
	Proposition~\ref{p:adj-algebra}.

	(2) Let $\chi$ be a multiplicative mean on ${\adj}(G)$.
	The map $f\mapsto m(f,\chi)$ is multiplicative and contractive.
	It maps $m_{\adj}(G)$ into itself by introversion, using the
	restriction of $\chi$ to this subspace. Hence it preserves the
	closed algebra generated by $m_{\adj}(G)$.
	For the assertion about $\SUC(G)$ apply Lemmas~\ref{p:qLE}
	and~\ref{l:pu} and Theorem~\ref{t:SUC}(b). Indeed, a left
	m-introverted subalgebra is right translation invariant by
	taking point evaluations for $\chi$. If necessary one may first
	pass to its uniform closure, since every multiplicative mean on
	the closure restricts to one on the original algebra.

	(3) By (2) and Fact~\ref{f:adm}(1), $G\to G^{\adj}$ is a right
	topological semigroup compactification. By
	Theorem~\ref{t:conditions-new}(1),(4) such a compactification
	is an operator compactification iff its algebra is intro-generated.
	Now use (1) and the correspondence between domination of
	compactifications and inclusion of their algebras.

	(4) This follows from Corollary~\ref{c:adjisSUC},
	Proposition~\ref{p:adj-algebra} and Theorem~\ref{t:LE-adj} below.
	The first map is a map of $G$-compactifications. In general
	$G\to G^{\UC}$ need not be a semigroup compactification
	(Theorem~\ref{t:conclusions}(5)).
\end{proof}

\subsection*{Locally equicontinuous systems and adjoint continuity}

\begin{lem} \label{l:LE-measures}
	Let $X$ be a compact LE $G$-system with a jointly continuous
	action, $F\in C(X)$ and $\mu\in C(X)^*$. Then
	\[
	 \lim_{u\to e}\sup_{g\in G}
	 \int_X |F(gux)-F(gx)|\,d|\mu|(x)=0.
	\]
\end{lem}
\begin{proof}
	Suppose that for some $\eps>0$ every neighborhood of $e$
	contains a $u$ for which the integral exceeds $\eps$ for some
	$g\in G$. We choose $u_n,g_n\in G$ inductively. Let $D_n$
	consist of $e$ and all words of length at most $n$ in the
	elements $u_j,g_j$ and their inverses, $j<n$. Since $D_n$ is
	finite and $G$ acts continuously on the compact space $X$, we
	can choose $u_n$ and $g_n$ so that
	\[
	 \max_{h\in D_n}\|Fhu_n-Fh\|_\infty<1/n,\qquad
	 \int_X |F(g_nu_nx)-F(g_nx)|\,d|\mu|(x)>\eps.
	\]

	Consider the countable subgroup $H$ generated by all $u_n,g_n$
	and give $H$ the discrete topology. The $H$-system $X$ is LE.
	Indeed, at each $x$ we restrict equicontinuity on
	$\overline{Gx}$ to the family $H$ on $\overline{Hx}$.
	In particular $F\in LE(X)$ for this action. By
	Theorem~\ref{l:LEand} the cyclic $H$-system
	\[
	 Y=\pi(X),\qquad \pi(x)(h)=F(hx)\quad(h\in H),
	\]
	is orbitwise light in $\RUC(H)$. Here $\pi(X)$ is already
	compact. Every fixed $h\in H$ belongs to $D_n$ for all
	sufficiently large $n$. Thus for each $x\in X$,
	\[
	 (u_n\pi(x))(h)=F(hu_nx)\longrightarrow F(hx)=\pi(x)(h)
	 \qquad(h\in H).
	\]
	All these functions belong to the orbit $H\pi(x)$. Hence
	\[
	 |F(g_nu_nx)-F(g_nx)|
	 \leq\|u_n\pi(x)-\pi(x)\|_\infty\longrightarrow0.
	\]
	The dominated convergence theorem, with bound $2\|F\|_\infty$,
	now contradicts the second inequality above. We have applied
	this theorem only to a sequence, without assuming that
	$u_n\to e$ in $G$.
\end{proof}

\begin{thm} \label{t:LE-adj}
	Let $G$ be a topological group.
	\ben
	\item $LE(G)\subseteq m_{\adj}(G)$.\index[s]{$LE(G)$} In Theorem~\ref{t:LEmat}(2)
	one can choose the co-representation to be adjoint continuous
	and, at the same time, $Y$ to be isomorphic to $X_f$ and to
	separate the points of $V$.
	\item If $X$ is a compact LE $G$-system with a jointly continuous
	action, then $P(X)$ and $B_{C(X)^*}$ with their weak star
	topologies are SUC.
	\item For such $X$ every cyclic system $X_F$, $F\in C(X)$,
	belongs to ${\mathcal Adj}$. Thus $X$ is isomorphic to a
	subsystem of a product of members of ${\mathcal Adj}$. If $X$
	is metrizable, then $X\in{\mathcal Adj}$.
	\een
\end{thm}
\begin{proof}
	(1) Let $f\in LE(G)$. By Theorem~\ref{l:LEand}, $X_f$ is LE.
	For $\lambda\in P(X_f)$ and $F=F_e$, Lemma~\ref{l:LE-measures}
	gives
	\[
	 \sup_{g\in G}|q_\lambda(gu)-q_\lambda(g)|
	 \leq\sup_{g\in G}\int_{X_f}|F(gux)-F(gx)|\,d\lambda(x)
	 \longrightarrow0
	\]
	as $u\to e$, where $q_\lambda(g)=\lambda(Fg)$.
These barycenters fill $Q_f\subseteq\RUC(G)$. Hence
$Q_f\subseteq\UC(G)$ and Theorem~\ref{t:adj-coeff} applies.
Its proof of (4)$\Rightarrow$(1) gives adjoint continuity for
the very co-representation used in Theorem~\ref{t:LEmat}, with
$Y=\a(X_f)$ as in \eqref{eq:SUC-cyclic}.

	(2) The action on $C(X)$ is strongly continuous, so the dual
	action on $B_{C(X)^*}$ is jointly weak star continuous. For
	$\mu\in B_{C(X)^*}$ and $F\in C(X)$,
	\[
	 |\lan F,gu\mu-g\mu\ran|
	 \leq\int_X |F(gux)-F(gx)|\,d|\mu|(x).
	\]
	Apply Lemma~\ref{l:LE-measures} to the finitely many functions
	determining a basic weak star entourage. This proves the SUC
	property at $\mu$. The same holds on the compact invariant
	subspace $P(X)$.

	(3) Since $F\in LE(X)$, the compact system $X_F=F_\sharp(X)$
is LE by Theorem~\ref{l:LEand}. By (2), $B_{C(X_F)^*}$ is SUC.
Thus $q_\lambda(g)=\lan F_e,g\lambda\ran$ is left uniformly
continuous for each $\lambda$ in this ball, hence by scaling for
every $\lambda\in C(X_F)^*$. As in the proof of
Theorem~\ref{t:adj-coeff}, \eqref{eq:SUC-interpolation} now gives
adjoint continuity, and $x\mapsto j^*\delta_x$ embeds $X_F$.

	Finally the maps $F_\sharp\colon X\to X_F$ separate points as
	$F$ runs over any separating family in $C(X)$, since
	$F_\sharp(x)(e)=F(x)$. Their diagonal product embeds $X$.
	For compact metrizable $X$ we may take a countable family and
	apply the countable product argument in
	Proposition~\ref{p:adj-algebra}.
\end{proof}

\begin{cor} \label{c:adj-SIN} \AIproofmark[OpenAI Codex]
	Let $G$ be a topological group.
	\ben
\item If $G$ is a $k$-space, in particular if $G$ is locally
compact or metrizable, then
\[
 m_{\adj}(G)={\adj}(G)=\SUC(G).
\]
Moreover, for every compact SUC $G$-system $X$, both $P(X)$ and
$B_{C(X)^*}$ with their weak star topologies are SUC.
	\item If $G$ is a SIN group, in particular if $G$ is abelian, then
	\[
	 m_{\adj}(G)={\adj}(G)=\SUC(G)=\UC(G)=\RUC(G).
	\]
	\item We have
	\[
	 LE(G)=m_{\adj}(G)\quad\Longleftrightarrow\quad LE(G)={\adj}(G).
	\]
	\een
\end{cor}
\begin{proof}
(1) We prove the estimate of Lemma~\ref{l:LE-measures} for a
compact SUC system $X$. For $F\in C(X)$ and $\mu\in C(X)^*$ put
\[
 D(v,w)=\sup_{g\in G}\int_X |F(gvx)-F(gwx)|\,d|\mu|(x).
\]
This is a pseudometric on $G$. Fix a compact $K\subseteq G$ and
$u\in K$. Suppose that $D(v,u)$ fails to tend to zero as $v\to u$
in $K$. For some $\eps>0$ we can choose $u_n\in K$, $g_n\in G$
inductively so that
\[
 \int_X |F(g_nu_nx)-F(g_nux)|\,d|\mu|(x)>\eps,\qquad
 \|Fg_ju_n-Fg_ju\|_\infty<1/n\quad(j<n).
\]
Indeed, the finitely many conditions on the right hold in a
neighborhood of $u$ by strong continuity on $C(X)$.

Fix $x\in X$. The functions $a_j(v)=F(g_jvx)$ on $K$ are
equicontinuous, since for $v\to w$,
\[
 \sup_j|a_j(v)-a_j(w)|
 \leq\sup_{h\in G}|F(h(w^{-1}v)x)-F(hx)|\longrightarrow0
\]
by the SUC property at $x$. Thus $p(v)=\sup_j|a_j(v)-a_j(u)|$
is continuous. By Dini's theorem the functions
$p_m(v)=\max_{j\leq m}|a_j(v)-a_j(u)|$ converge uniformly to $p$.
Hence for $n\geq2$,
\[
 |a_n(u_n)-a_n(u)|\leq p(u_n)
 \leq\|p-p_{n-1}\|_\infty+1/n\longrightarrow0.
\]
Dominated convergence, with bound $2\|F\|_\infty$, contradicts
the first inequality. We did not require $u_n\to u$.

Since $|D(v,e)-D(u,e)|\leq D(v,u)$, the function $v\mapsto D(v,e)$
is continuous on each compact subset and hence on $G$.
Thus $D(v,e)\to0$ as $v\to e$. As in Theorem~\ref{t:LE-adj}(2),
this gives the assertions about the dual ball and $P(X)$.

For $f\in\SUC(G)$ take $X=X_f$ (Theorem~\ref{p:X_fin}) and $F=F_e$.
Every $q\in Q_f$ has the form $q(g)=\int_X F(gx)\,d\mu(x)$ with
$\mu\in P(X)$. Thus $\sup_g|q(gv)-q(g)|\leq D(v,e)\to0$.
Since $Q_f\subseteq\RUC(G)$, we get $Q_f\subseteq\UC(G)$.
Apply Theorem~\ref{t:adj-coeff} and Corollary~\ref{c:adjisSUC}.

	(2) For a SIN group $\RUC(G)=\LUC(G)$. Thus every $f\in\RUC(G)$
	satisfies (2) of Theorem~\ref{t:adj-coeff}, since
	$m(f,\lambda)\in\RUC(G)$ for every $\lambda\in\RUC(G)^*$.

	(3) Use Theorem~\ref{t:LE-adj}, Proposition~\ref{p:adj-algebra}
	and the fact that $LE(G)$ is a uniformly closed unital algebra.
\end{proof}

In (1) it suffices that $G$ be a $k_{\R}$-space, i.e., every real
function on $G$ continuous on each compact subset is continuous.
Indeed, we used this only for $v\mapsto D(v,e)$.

\subsection*{Examples and counterexamples}

\begin{ex} \label{e:adj-Z}
	For $G=\Z$ and $G=\R$ we have
	\[
	 LE(G)\subsetneqq m_{\adj}(G)={\adj}(G)=\SUC(G)=\UC(G).
	\]
	By Corollary~\ref{c:adj-SIN}(2) it remains to prove the strict
	inclusion. For $0\ne k\in\Z$ let $\nu_2(k)$ be the largest integer
	$s\geq0$ such that $2^s$ divides $k$. Put
	\[
	 f(0)=1,\qquad
	 f(k)=
	 \begin{cases}
	  1 & \text{if $\nu_2(k)$ is even},\\
	  0 & \text{if $\nu_2(k)$ is odd}
	 \end{cases}
	 \qquad (k\ne0).
	\]
	Let $t_n=2^{2n}$. For each fixed $k\ne0$ and $2n>\nu_2(k)$
	we have $\nu_2(k+t_n)=\nu_2(k)$, and $f(t_n)=f(0)=1$.
	Thus $R_{t_n}f\to f$ pointwise. On the other hand,
	\[
	 \|R_{t_n}f-f\|_\infty=1,
	\]
	since $f(2t_n)=0$ and $f(t_n)=1$. Hence the pointwise and
	norm topologies differ on the orbit of $f$ in $X_f$. By
	Theorem~\ref{l:LEand}, $f\notin LE(\Z)$, while
	$f\in\UC(\Z)=l_\infty(\Z)$.

	Extend $f$ to $\widetilde f$ on $\R$ by linear interpolation
	on every $[k,k+1]$. This function is bounded and $1$-Lipschitz.
	Since the $t_n$ are integers, convergence of the translates
	at the endpoints of each interval gives
	$R_{t_n}\widetilde f\to\widetilde f$ pointwise on $\R$.
	The same estimate at $t_n$ gives
	$\|R_{t_n}\widetilde f-\widetilde f\|_\infty=1$. Again apply
	Theorem~\ref{l:LEand}.
\end{ex}

\begin{ex} \label{e:adj-product}
	There exists a topological group $H$ for which
	\[
	 LE(H)\subsetneqq m_{\adj}(H)\subsetneqq{\adj}(H).
	\]
	Moreover, the product of two members of $m_{\adj}(H)$ need
	not belong to $m_{\adj}(H)$.

	Let $H=\operatorname{Sym}(\N)$ be the full permutation group,
	including permutations with infinite support. For every finite
	partition $\Pcal$ of $\N$ put
	\[
	 U_{\Pcal}=\{h\in H:hB=B\ \text{for every }B\in\Pcal\}.
	\]
	Take these subgroups as a neighborhood base at $e$. The cells
	of $\Pcal$ may be arbitrary subsets of $\N$. Common refinements
	give intersections and $hU_{\Pcal}h^{-1}=U_{h\Pcal}$, so this
	defines a group topology. Partitions with singleton cells show
	that the topology is Hausdorff and finer than the usual topology
	of pointwise convergence on $S(\N)$.

In fact, $H$ is nondiscrete and all its compact subsets are finite
(Exercise~\ref{ex:SUC-partitions}). In particular $H$ is not
a $k$-space and is not first countable.

	Consider the isometric co-representation on $V=\ell_1(\N)$
	and the corresponding dual action on $V^*=\ell_\infty(\N)$,
	\[
	 e_i h=e_{h^{-1}i},\qquad (hx)_i=x_{h^{-1}i}.
	\]
	Indeed, $(e_i h)k=e_i(hk)$ and $(hx)_i=\lan e_i h,x\ran$.
	Every finitely supported vector of $V$ has an open stabilizer.
	The same is true of every finite-valued $x\in V^*$, by taking
	the partition into its level sets. These vectors are norm dense
	in the respective spaces. Since the operators are isometries,
	both actions are norm continuous. Thus the co-representation
	is adjoint continuous.

	Take $x_0\in\{-1,1\}^{\N}$ with both signs occurring infinitely
	often. For $i\in\N$ we have
	\[
	 a_i(h):=x_0(h^{-1}i)=m_{e_i,x_0}(h)\in m_{\adj}(H),
	\]
	where $x_0(j)$ denotes the $j$-th coordinate of $x_0$.
	Let $s_n$ be transpositions with pairwise disjoint supports,
	each interchanging two coordinates of $x_0$ of opposite signs.
	For fixed $h$, $s_n$ eventually fixes $h^{-1}1$. Hence
	$R_{s_n}a_1\to a_1$ pointwise. For each $n$ we may choose $h$
	with $h^{-1}1$ in the support of $s_n$, so
	$\|R_{s_n}a_1-a_1\|_\infty=2$. By Theorem~\ref{l:LEand},
	$a_1\notin LE(H)$.

	Now $f=a_1a_2$ belongs to ${\adj}(H)$ by
	Proposition~\ref{p:adj-algebra}. We show that
	$f\notin m_{\adj}(H)$. Partition $\N$ into pairs
$P_1,P_2,\ldots$. On $X=\{-1,1\}^{\N}$ take the distribution
$\mu$ of independent fair signs, one sign for each pair, repeated
on both its members. Put $F(x)=x_1x_2$. Since $Hx_0$ is dense in
$X$ (any finite pattern occurs), the continuous equivariant
map $x\mapsto(h\mapsto F(hx))$, sending $x_0$ to $f$, has image $X_f$.
The barycenter of the image of $\mu$ therefore belongs to $Q_f$.
Independence gives
	\[
q(h)=\int_X F(hx)\,d\mu(x)=
	 \begin{cases}
	  1 & \text{if $h^{-1}1$ and $h^{-1}2$ belong to the same pair},\\
	  0 & \text{otherwise}.
	 \end{cases}
	\]

	For any $\Pcal$ choose $b,c$ in the same infinite cell of
	$\Pcal$ but in different pairs, and denote by $b'$ the partner
	of $b$. Let $u\in U_{\Pcal}$ interchange $b$ and $c$ and fix
	all other indices. Choose $h$ with $h^{-1}1=b$ and $h^{-1}2=b'$.
	Then $q(h)=1$ and $q(hu)=0$. Thus $q\notin\LUC(H)$, which
	excludes $f$ from $m_{\adj}(H)$ by Theorem~\ref{t:adj-coeff}(4).
	The inclusions follow from Theorem~\ref{t:LE-adj} and
	Proposition~\ref{mat-qLE}.
\end{ex}

With the dynamical definition of ${\adj}(G)$ in
\cite[Definition~6.13(3)]{GM-NewAlg08}, Example~\ref{e:adj-product}
shows that the identification of ${\adj}(G)$ with the individual
matrix coefficients in \cite[Theorem~9.3(4)]{GM-NewAlg08} requires
correction. The corrected assertion is Theorem~\ref{t:matrix}(4),
proved in Proposition~\ref{p:adj-algebra}.

Example~\ref{e:adj-product} also shows that $\SUC(H)$ need not
be invariant under inversion. Indeed, let
$b(h)=a_1(h^{-1})=x_0(h1)$. Since $a_1\in\UC(H)$, we have
$b\in\UC(H)$. Choose $t_n\in H$ with $t_n1=n$ and a free
ultrafilter $\mathcal U$ on $\N$. Then
\[
 q(h)=\lim_{n\to\mathcal U}(R_{t_n}b)(h)
     =\lim_{n\to\mathcal U}x_0(hn)
\]
defines an element of $X_b$. For any finite partition $\Pcal$
the cell $B$ belonging to $\mathcal U$ is infinite. Split $B$
into two infinite sets $I,I'$ with $I\in\mathcal U$. Let
$u\in U_{\Pcal}$ interchange $I$ and $I'$ by a bijection and
its inverse, fixing the complement. Choose $h\in H$ sending $I$
into the positive sign class of $x_0$ and $I'$ into the negative
one. To do this, first reserve in the positive class a set of
cardinality $|\N\setminus B|$ with infinite complement in that
class, as the image of $\N\setminus B$. Map $I$ and $I'$
bijectively onto the remaining positive and negative classes,
respectively. Then $q(h)=1$ and $q(hu)=-1$. Thus
$q\notin\LUC(H)$, so $b\notin\SUC(H)$ by Theorem~\ref{p:X_fin}.
Since $a_1\in m_{\adj}(H)\subseteq{\adj}(H)\subseteq\SUC(H)$,
the same failure of invariance holds for ${\adj}(H)$ and
$m_{\adj}(H)$.

\newcounter{SUCstep}[thm]
\newcommand{\SUCstep}[1]{\refstepcounter{SUCstep}\emph{Step \arabic{SUCstep}. #1}}

\begin{thm} \label{t:adj-proper-SUC} \AIproofmark[OpenAI Codex]
	\index[s]{$LE(G)$}\index[s]{$m_{\adj}(G)$}\index[s]{${\adj}(G)$}%
	\index[s]{$\SUC(G)$}%
	There exists a topological group $G$ such that
	\[
	 LE(G)\subsetneqq m_{\adj}(G)\subsetneqq{\adj}(G)
	 \subsetneqq\SUC(G).
	\]
Moreover, there exist a compact metrizable SUC $G$-system $Y$
consisting of a single orbit, with all point stabilizers open,
$y_0\in Y$ and $F\in C(Y)$ such that the function $p(g)=F(gy_0)$ does
	not belong to ${\adj}(G)$.
\end{thm}
\begin{proof}
\SUCstep{The group and its compact SUC system.}
	Let $H$ be the topological group of Example~\ref{e:adj-product}.
	Put $Z=\{-1,1\}^{\N}$ with coordinatewise multiplication and
	the product topology. Denote by $D=\{\ch,-\ch\}$ the subgroup
	of constant signs and write $[x]=\{x,-x\}$ for $x\in Z$.
	We use the same quotient group with two topologies,
	\[
	 K=(Z/D)_d,\qquad Y=Z/D,
	\]
	where $K$ is discrete and $Y$ has the compact quotient topology.
	The map $[x]\mapsto(x_1x_i)_{i\ne1}$ is a continuous bijection
	onto $\{-1,1\}^{\N\setminus\{1\}}$, hence a homeomorphism.
	In particular, $Y$ is metrizable.

	The action $(hx)_i=x_{h^{-1}i}$ of $H$ on $Z$ by automorphisms
	preserves $D$. For each $x$, the subgroup preserving the level
	sets of $x$ is open in $H$ and fixes $[x]$. Hence the induced
	action of $H$ on $K$ is continuous. Form the topological
	semidirect product $G=K\rtimes H$ with the product topology.
	We identify $K$ and $H$ with their canonical subgroups and
	write the elements of $G$ as $[x]h$. Thus $H$ is open in $G$ and
	\[
	 ([x]h)([y]k)=[x(hy)]hk,\qquad h[x]=[hx]h.
	\]

	The action of $H$ on $Z$ is jointly continuous, since near
	any given $h$ we can keep the values of $h^{-1}$ on a given
	finite set fixed. The quotient map $Z\to Y$ is open, hence
	so is $H\times Z\to H\times Y$. Thus the induced action on $Y$
	is jointly continuous. Since $K$ is discrete and acts on $Y$
	by translations, we obtain a jointly continuous transitive action
	\[
	 G\times Y\to Y,\qquad ([x]h)[y]=[x(hy)].
	\]
	The stabilizer in $G$ of each $[y]$ contains the open subgroup
	of $H$ preserving the level sets of $y$. For every $u$ in this
	subgroup we have $gu[y]=g[y]$ for all $g\in G$. Thus $Y$ is SUC
by Definition~\ref{d:SUC}. The orbit maps are not open, since
$Y$ has no isolated points (compare Proposition~\ref{hom}).
The continuous function $x\mapsto x_1x_2$
	on $Z$ is unchanged by replacing $x$ by $-x$, so it induces
	$F\in C(Y)$. Taking $y_0=[\ch]$ we get
	\[
	 p([x]h)=F(([x]h)y_0)=x_1x_2,\qquad p\in\SUC(G).
	\]

\SUCstep{A necessary condition for membership in ${\adj}(G)$.}\label{step:adj-test}
	Suppose $p\in{\adj}(G)$. By Definition~\ref{d:adj}, write
	$p(g)=F_0(gz_0)$ on a compact $G$-system $X\in{\mathcal Adj}$
	with $z_0\in X$, $F_0\in C(X)$ and a proper adjoint continuous
	representation $(h_0,\a)$ on a Banach space $V$. The function
	$F_0\circ\a^{-1}$ is uniformly continuous on the weak star
	compact space $\a(X)$. Thus there exist $v_1,\ldots,v_d\in V$
	and $\gamma>0$ such that
	\[
	 \max_{1\leq i\leq d}|\lan v_i,\a(z)-\a(z')\ran|<\gamma
	 \quad\Longrightarrow\quad |F_0(z)-F_0(z')|<1.
	\]
	Put $a_i=m_{v_i,\a(z_0)}\in m_{\adj}(G)$ and
	$\mathbf a=(a_1,\ldots,a_d)$. With the maximum norm on $\R^d$,
	equivariance and the fact that $p$ takes only the values $1,-1$
	give
	\[
	 \|\mathbf a(g)-\mathbf a(g')\|<\gamma
	 \quad\Longrightarrow\quad p(g)=p(g')\qquad(g,g'\in G).
	\]
	We will contradict this for an arbitrary finite family of
	coefficients by finding $g,g'$ with opposite values of $p$ and
	$\|\mathbf a(g)-\mathbf a(g')\|\leq11\delta$, where
	$0<\delta<\gamma/11$.

We will use $m_{\adj}(G)\subseteq\UC(G)$ and the fact that for
every mean $\lambda$ on $\ell_\infty(G)$ the coordinates of
$g\mapsto\lambda(t\mapsto\mathbf a(gt))$ again belong to
$m_{\adj}(G)$. This follows directly from the proof of
(1)$\Rightarrow$(2) in Theorem~\ref{t:adj-coeff}, by restriction
of $\lambda$. We apply means coordinatewise.

\SUCstep{Double cosets.}\label{step:adj-cosets}
	Since $H$ is open in $G$ and each $a_i\in\UC(G)$, we can choose
	a finite partition of $\N$ with stabilizer $W\leq H$ such that
	\[
	 \|\mathbf a(w_1gw_2)-\mathbf a(g)\|<\delta
	 \qquad(g\in G,\ w_1,w_2\in W).
	\]
	Indeed, take a common neighborhood for the two uniform
	continuity estimates with error $\delta/2$ for all $a_i$.
	Refining the partition, first isolate $1,2$ and then split
	all finite cells into singletons. Thus
	\[
	 \N=J\sqcup B_1\sqcup\cdots\sqcup B_r,
	 \qquad \{1,2\}\subseteq J,
	\]
	where $J$ is the finite set of singleton points and all $B_i$
	are infinite. The subgroup $W$ fixes $J$ pointwise and preserves
	each $B_i$ setwise.

Put $B=B_1$. Call $(x,h)\in Z\times H$ \emph{admissible} if
$h$ fixes the complement of $J\cup B$ pointwise, $hJ\subseteq B$
and both signs occur infinitely often in $x$ on each $B_i$.
Record the two sign vectors
\[
 \sigma=(x_j)_{j\in J},\qquad \tau=(x_{hj})_{j\in J}.
\]
If admissible pairs $(x,h)$ and $(y,k)$ have the same data,
then $[x]h$ and $[y]k$ lie in the same $W$-double coset.
Indeed, let $w$ fix $J$ pointwise and send $hj$ to $kj$ for $j\in J$.
Complete $w$ within each $B_i$ by matching the remaining signs
of $x$ and $y$. Both sign classes are still infinite, so $w\in W$
and $wx=y$. Also $w'=h^{-1}w^{-1}k$ fixes $J$ pointwise and
preserves every $B_i$ with $i>1$, hence also $B$. Thus $w'\in W$
and $w([x]h)w'=[y]k$.

\SUCstep{A sequence of permutations and a finite table.}\label{step:adj-table}
Choose disjoint copies $J_n=\{j_n:j\in J\}$ of $J$ in $B$,
leaving an infinite complement in $B$. Let $h_n$ interchange
$j$ and $j_n$ for every $j\in J$ and fix all other indices.
Outside $J\cup\bigcup_n J_n$ fix signs so that both occur
infinitely often in each $B_i$. Whatever signs we prescribe on
$J$ and the $J_n$, the pairs $(x,h_n)$ are admissible.
	Thus all $(\sigma,\tau)\in\{-1,1\}^J\times\{-1,1\}^J$ occur.
	For each such pair of vectors choose an admissible representative
	$(x,h)$ and set $C(\sigma,\tau)=\mathbf a([x]h)$. We can arrange
	that
	\[
	 C(-\sigma,-\tau)=C(\sigma,\tau).
	\]
Indeed, take $(-x,h)$ for the opposite pair, since $[-x]=[x]$
and admissibility is unchanged. By Step~\ref{step:adj-cosets},
for every admissible $(x,h)$ with data $(\sigma,\tau)$,
\begin{equation}\label{eq:adj-table}
 \|\mathbf a([x]h)-C(\sigma,\tau)\|<\delta.
\end{equation}

\SUCstep{First application of introversion.}\label{step:adj-first}
	We show that
	\[
	 \|C(\sigma,\tau)-C(\sigma,\tau')\|\leq3\delta
	 \qquad(\sigma,\tau,\tau'\in\{-1,1\}^J).
	\]
	Fix a free ultrafilter $\Ucal$ on $\N$ and put
	\[
	 \lambda_1(f)=\lim_{n\to\Ucal}f(h_n),\qquad
	 \mathbf b(g)=\lim_{n\to\Ucal}\mathbf a(gh_n).
	\]
Since $\lambda_1$ is a mean on $\ell_\infty(G)$, Step~\ref{step:adj-test} gives
	$\mathbf b\in\LUC(G)^d$. Choose a refinement of the partition
	defining $W$ whose stabilizer $W'\subseteq W$ satisfies
	\[
	 \|\mathbf b(gu)-\mathbf b(g)\|<\delta
	 \qquad(g\in G,\ u\in W').
	\]

	For each $n$ record the cell of the refined partition containing
	$j_n$ for every $j\in J$. There are only finitely many possible
	$J$-tuples of cells. Hence there is a set $S\in\Ucal$ on which
	this tuple is constant. Split $S$ into two infinite subsets
	$I,I'$ with $I\in\Ucal$, using the fact that exactly one of
	the two subsets belongs to $\Ucal$. Choose a bijection
	$\rho\colon I\to I'$. Let $u$ interchange
	\[
	 j_n\ \longleftrightarrow\ j_{\rho(n)}
	 \qquad(n\in I,\ j\in J)
	\]
	and fix all remaining indices. These transpositions are disjoint
	and each interchanges points in the same cell. Thus $u\in W'$.
	Here we use the fact that $H$ contains permutations with
	infinite support.

Given $\sigma,\tau,\tau'$, keep the fixed signs of
Step~\ref{step:adj-table} and prescribe
	\[
	 x_j=\sigma_j,\qquad
	 x_{j_n}=\tau_j\ (n\in I),\qquad
	 x_{j_n}=\tau'_j\ (n\in I')\qquad(j\in J),
	\]
	with arbitrary signs elsewhere. For $n\in I$ the pair $(x,h_n)$
has data $(\sigma,\tau)$. Since $uh_n$ is supported on $J\cup B$
and $uh_nj=j_{\rho(n)}$, the pair $(x,uh_n)$ is admissible
with data $(\sigma,\tau')$. Apply \eqref{eq:adj-table} to
$[x]h_n$ and $[x]uh_n$ and take limits along
	$\Ucal$. Since $I\in\Ucal$, we obtain
	\[
	 \|\mathbf b([x])-C(\sigma,\tau)\|\leq\delta,\qquad
	 \|\mathbf b([x]u)-C(\sigma,\tau')\|\leq\delta.
	\]
	Together with the estimate for $\mathbf b$ this proves the
	$3\delta$ bound.

In particular, $C(-\sigma,\tau)=C(\sigma,-\tau)$ by Step~\ref{step:adj-table}.
	Taking $\tau'=-\tau$ and writing
	\[
	 C_e(\sigma,\tau)=\tfrac12\big(C(\sigma,\tau)+C(-\sigma,\tau)\big)
	\]
	for the even part in the first variable, we obtain
	\[
	 \|C(\sigma,\tau)-C_e(\sigma,\tau)\|\leq\tfrac32\delta.
	\]

\SUCstep{Second application of introversion.}\label{step:adj-second}
	Fix $\sigma,\sigma',\tau\in\{-1,1\}^J$. We will prove that
	\[
	 \|C_e(\sigma,\tau)-C_e(\sigma',\tau)\|\leq6\delta.
	\]

	For each $N\geq1$ take $\eta=(\eta_1,\ldots,\eta_N)\in\{-1,1\}^N$
	and set $\eta_k=1$ for $k>N$. Define $x^\eta\in Z$ by the fixed
assignment of Step~\ref{step:adj-table} and by
	\[
	 x^\eta_j=\tau_j,\qquad
	 x^\eta_{j_k}=\eta_k\sigma_j\qquad(j\in J,\ k\geq1).
	\]
	Define a single mean on $\ell_\infty(G)$ by
	\[
	 \lambda_2(f)=\lim_{N\to\Ucal}2^{-N}
	 \sum_{\eta\in\{-1,1\}^N} f([x^\eta]).
	\]
	Each finite average is a positive normalized linear functional,
	and these properties pass to the ultrafilter limit. In particular,
	no measurability assumption on $f$ is needed. Put
	\[
	 \mathbf d(g)=\lambda_2\big(t\mapsto\mathbf a(gt)\big)
	 =\lim_{N\to\Ucal}2^{-N}
	 \sum_{\eta\in\{-1,1\}^N}\mathbf a(g[x^\eta]).
	\]
By Step~\ref{step:adj-test}, $\mathbf d\in\LUC(G)^d$. We have fixed $\lambda_2$
	and $\mathbf d$ before choosing the two indices and the small
	permutation used below.

Let $u$ permute $\bigcup_k J_k$ and fix its complement pointwise,
allowing $u=e$. Put $l=h_nu$ and $x=x^\eta$. Then $l[x]=[lx]l$.
The pair $(lx,l)$ is admissible, since $l$ is supported on $J\cup B$,
$lJ=J_n$ and $l$ fixes every coordinate with a prescribed sign
outside $J\cup\bigcup_k J_k$. As $h_n=h_n^{-1}$, its data are
	\[
	 (lx)_j=x_{u^{-1}h_nj}=x_{u^{-1}j_n},\qquad
	 (lx)_{lj}=x_j=\tau_j \qquad(j\in J).
	\]
Thus the second vector is always $\tau$.

For $u=e$ the first vector is $\eta_n\sigma$. Thus \eqref{eq:adj-table} gives
	\[
\|\mathbf a(h_n[x^\eta])-C(\eta_n\sigma,\tau)\|<\delta.
	\]
	For each fixed $n$ and every $N\geq n$, half the choices of
	$\eta$ give each value of $\eta_n$. The average of the table
	values is therefore $C_e(\sigma,\tau)$. Since every cofinite
	set belongs to $\Ucal$, we get
	\[
\|\mathbf d(h_n)-C_e(\sigma,\tau)\|\leq\delta
	 \qquad(n\geq1).
	\]

	Now take a refinement of the partition defining $W$ with
	stabilizer $W''\subseteq W$ such that
	\[
	 \|\mathbf d(gu)-\mathbf d(g)\|<\delta
	 \qquad(g\in G,\ u\in W'').
	\]
	By finiteness of the set of $J$-tuples of cells, choose distinct
	$n,m$ such that $j_n$ and $j_m$ are in the same cell for each
	$j\in J$. Put $J_0=\{j\in J:\sigma_j\ne\sigma'_j\}$.
	Let $u$ interchange $j_n$ and $j_m$ for $j\in J_0$ and fix
	every other index. Then $u\in W''$ and
$\|\mathbf d(h_nu)-\mathbf d(h_n)\|<\delta$.

For $l=h_nu$ the computation above now gives
	\[
	 (lx^\eta)_j=
	 \begin{cases}
	  \eta_n\sigma_j & (j\in J\setminus J_0),\\
	  \eta_m\sigma_j & (j\in J_0).
	 \end{cases}
	\]
	When $\eta_m=\eta_n$ the first vector is $\eta_n\sigma$.
	When $\eta_m=-\eta_n$ it is $\eta_n\sigma'$, since
	$\sigma'_j=-\sigma_j$ precisely on $J_0$. For every
	$N\geq\max\{n,m\}$ the four choices of $(\eta_n,\eta_m)$
	have equal weights. The first vectors, counted with multiplicity,
	are $\sigma,-\sigma,\sigma',-\sigma'$ and the second vector
	remains $\tau$. Thus the average of the four table values is
	\[
	 \tfrac12\big(C_e(\sigma,\tau)+C_e(\sigma',\tau)\big).
	\]
Applying \eqref{eq:adj-table} to $h_nu[x^\eta]$, averaging and passing to
	the ultrafilter limit, we obtain
	\[
\left\|\mathbf d(h_nu)-
	 \tfrac12\big(C_e(\sigma,\tau)+C_e(\sigma',\tau)\big)\right\|
	 \leq\delta.
	\]
	Consequently,
	\[
	 \begin{aligned}
	 \tfrac12\|C_e(\sigma,\tau)-C_e(\sigma',\tau)\|
&\leq \|C_e(\sigma,\tau)-\mathbf d(h_n)\|\\
&\quad+\|\mathbf d(h_n)-\mathbf d(h_nu)\|+\delta\\
	 &\leq3\delta.
	 \end{aligned}
	\]
	This proves the required $6\delta$ estimate.

\SUCstep{Separation and the three strict inclusions.}
By Steps~\ref{step:adj-first} and~\ref{step:adj-second},
	\[
	 \begin{aligned}
	 \|C(\sigma,\tau)-C(\sigma',\tau)\|
	 &\leq\|C(\sigma,\tau)-C_e(\sigma,\tau)\|\\
	 &\quad+\|C_e(\sigma,\tau)-C_e(\sigma',\tau)\|\\
	 &\quad+\|C_e(\sigma',\tau)-C(\sigma',\tau)\|\\
	 &\leq\tfrac32\delta+6\delta+\tfrac32\delta=9\delta.
	 \end{aligned}
	\]
	Since $1,2\in J$, we may choose $\sigma,\sigma'$ with
	$\sigma_1\sigma_2=1$ and $\sigma'_1\sigma'_2=-1$. Fix any
	$\tau$ and take admissible pairs $(x,h)$ and $(y,k)$ with
data $(\sigma,\tau)$ and $(\sigma',\tau)$ as in Step~\ref{step:adj-table}.
	For $g=[x]h$ and $g'=[y]k$ we have $p(g)=1$ and $p(g')=-1$.
On the other hand, applying \eqref{eq:adj-table} twice gives
	\[
	 \|\mathbf a(g)-\mathbf a(g')\|
	 \leq\delta+9\delta+\delta=11\delta<\gamma.
	\]
This contradicts Step~\ref{step:adj-test}. Thus $p\in\SUC(G)\setminus{\adj}(G)$.

	Finally, the projection $\pi\colon G\to H$, $\pi([x]h)=h$,
	is a continuous homomorphic retraction. Let $a_1,a_2$ and
	$f=a_1a_2$ be as in Example~\ref{e:adj-product}. Composing the
	co-representation of $H$ with $\pi$ gives
	$a_i\circ\pi\in m_{\adj}(G)$ for $i=1,2$. Thus
	$f\circ\pi\in{\adj}(G)$ by Proposition~\ref{p:adj-algebra}.
	If $f\circ\pi$ were in $m_{\adj}(G)$, restriction of an adjoint
	continuous co-representation to $H$ would give $f\in m_{\adj}(H)$,
	contrary to Example~\ref{e:adj-product}.

	Similarly, $a_1\circ\pi\notin LE(G)$. Indeed, restricting a
	compact LE $G$-system to $H$ preserves local equicontinuity,
	since $\overline{Hx}\subseteq\overline{Gx}$ and the family of
	translations is smaller. Thus an LE realization of $a_1\circ\pi$
	would give one of $a_1$ by taking the closure of the $H$-orbit
	of the distinguished point, contradicting $a_1\notin LE(H)$.
	Together with Theorem~\ref{t:LE-adj} and
	Corollary~\ref{c:adjisSUC} this proves all three strict
	inclusions for $G$.
\end{proof}

In fact $X_p$ is isomorphic to $Y$ in Theorem~\ref{t:adj-proper-SUC}.
The map $y\mapsto(g\mapsto F(gy))$ is a continuous $G$-map of
$Y$ onto $X_p$, since it sends $y_0$ to $p$ and $Gy_0=Y$.
The translates of $F$ by $H$ include all the functions
$[x]\mapsto x_1x_i$, $i\ne1$. These separate the classes $[x]$,
so the map is injective and hence a homeomorphism. In particular,
$X_p\notin{\mathcal Adj}$, since otherwise $p\in{\adj}(G)$.

\begin{cor} \label{c:adj-nonintro}
	\index{compactification!operator}\index[t]{intro-generated algebra}%
	\index[t]{left m-introverted algebra}\index[t]{left introverted subspace}%
	For the group $G$ of Theorem~\ref{t:adj-proper-SUC} we have
	the following assertions.
	\ben
	\item The left introverted space $m_{\adj}(G)$ is not an algebra.
	\item ${\adj}(G)$ is intro-generated and left m-introverted,
	but is not left introverted.
	\item $\SUC(G)$ is left m-introverted, but is neither
	intro-generated nor left introverted.
	\item The canonical right topological semigroup compactification
	$G\to G^{\SUC}$ is not an operator compactification.
	\een
\end{cor}
\begin{proof}
	(1) By Theorem~\ref{t:adj-coeff}, $m_{\adj}(G)$ is left
	introverted and uniformly closed. If it were an algebra,
	Proposition~\ref{p:adj-algebra} would give
	$m_{\adj}(G)={\adj}(G)$.

	(2) Apply Corollary~\ref{c:adj-max}(1),(2). If ${\adj}(G)$
	were left introverted, its inclusion in $\UC(G)$ would give
	${\adj}(G)\subseteq m_{\adj}(G)$ by Theorem~\ref{t:adj-coeff},
	again a contradiction.

	(3) By Corollary~\ref{c:adj-max}(2), $\SUC(G)$ is left
	m-introverted. If it were intro-generated, then by
	Corollary~\ref{c:adj-max}(1) we would have
	$\SUC(G)\subseteq{\adj}(G)$, contradicting the last strict
	inclusion in Theorem~\ref{t:adj-proper-SUC}. In particular,
	$\SUC(G)$ cannot be left introverted, since a closed unital
	introverted algebra is generated by itself.

	(4) By Lemma~\ref{p:qLE}(5), $G\to G^{\SUC}$ is a right
	topological semigroup compactification. If it were an operator
	compactification, Theorem~\ref{t:conditions-new}(1),(4) would
	imply that $\SUC(G)$ is intro-generated, contrary to (3).
\end{proof}

\subsection{Conclusions about $H_+[0,1]$ and $\Is(\U_1)$}
\label{s:cor}

Using the reflexive triviality of $H_+[0,1]$ and results of
Uspenskij, Pestov \cite[Corollary~1.4]{Pe-new} deduces the
reflexive triviality of $\Is(\U_1)$, the isometry group of the
Urysohn sphere. A similar argument using the restriction of
compact $G$-systems to subgroups shows that $\Is(\U_1)$ is
SUC-trivial and LE-trivial.

Recall the following result of Uspenskij.

\begin{thm} \label{f:usp} \emph{(Uspenskij)}
	The group $\Is(\U_1)$ with the topology of pointwise convergence
	is a topologically simple Polish group. It contains a copy of
	every second countable Hausdorff topological group as a topological
	subgroup, in particular a copy of $H_+[0,1]$. See \cite{Usp-sub}
	(Theorems~1.7 and~1.8 in the preprint, arXiv:math/0004119)
	and \cite[p.~344]{Usp-comp}.
\end{thm}

Lemma \ref{l:observation} below is a generalized version of
Pestov's observation.
For SUC and LE we can argue directly with compact systems.

For a subgroup $G_1$ of $G_2$ we say that $G_2$ is
$G_1$-\emph{simple} if every non-trivial normal subgroup of $G_2$
containing $G_1$ is dense in $G_2$. A group is \emph{adjoint
continuous trivial} if all its adjoint continuous co-representations
are trivial. For a class $\mathcal K$ of Banach spaces,
$\mathcal K$-\emph{triviality} means that every strongly continuous
representation on a member of $\mathcal K$ is trivial. In either
definition we may pass between representations and co-representations
by composition with inversion.

\begin{lem} \label{l:observation}
	Let $G_1$ be a non-trivial topological subgroup of a topological
	group $G_2$ and suppose that $G_2$ is $G_1$-simple. If $G_1$ is
	(1) $\SUC$-trivial, (2) LE-trivial, (3) adjoint continuous
	trivial or (4) $\mathcal K$-trivial, then the corresponding
	assertion holds for $G_2$.
\end{lem}
\begin{proof}
	In cases (1) and (2) let $X$ be a compact $G_2$-system with a
	jointly continuous action, SUC or LE, respectively. The
	restricted $G_1$-system has the same
	property. For $\SUC$ intersect the identity neighborhood in
	Definition~\ref{d:SUC} with $G_1$. For LE use
	$\overline{G_1x}\subseteq\overline{G_2x}$ and restrict the
	family of translations to $G_1$. Thus for each $x\in X$ and
	$F\in C(X)$ the function
	$g\mapsto F(gx)$ on $G_1$ is constant by the assumption on $G_1$.
	Since $C(X)$ separates points, $G_1$ fixes every point of $X$.
	The kernel of the action is a closed normal subgroup of $G_2$
	containing $G_1$, so it equals $G_2$. Hence every such system
	is trivial, proving (1) and (2).

	In (3) and (4) the restriction to $G_1$ of any continuous
	(co)representation of $G_2$ of the indicated class belongs to
	the same class and is therefore trivial. Again its kernel is
	a closed normal subgroup of $G_2$ containing $G_1$, so it
	equals $G_2$.
\end{proof}

Note that if $G_2$ is \emph{topologically simple}, that is
$\{e\}$-simple, then it is $G_1$-simple for every subgroup.

The following theorem sums up some of our results concerning the
topological groups $H_+[0,1]$ and $\Is(\U_1)$.

\begin{thm} \label{t:conclusions}
	Let $G$ be one of the groups $H_+[0,1]$ or $\Is(\U_1)$. \ben
	\item
	The compactifications
	$G^{\SUC}, G^{LE}, G^{\Asp}, G^{\WAP}$ are trivial.
	\item
	Every adjoint continuous (co)representation of the group $G$ is
	trivial.
	\item
	Every continuous Asplund (co)representation of the group $G$ is
	trivial.
	\item Every (co)representation $h\colon G \to \Is(V)$
	on a \emph{separable} Asplund space $V$ is trivial.
	\item
	The algebra $\UC(G)$ and the ambit $(G^{\UC},i(e))$ are not
	point-universal. In particular, the map $i\colon G\to G^{\UC}$
	is not a right topological semigroup compactification of $G$. \een
\end{thm}
\begin{proof}
	(1) By Theorem~\ref{interval}, $H_+[0,1]$ is SUC-trivial.
	By Theorem~\ref{f:usp}, $G_2=\Is(\U_1)$ is topologically
	simple and contains a topological copy $G_1$ of $H_+[0,1]$.
	Hence $G_2$ is $G_1$-simple. By Lemma~\ref{l:observation},
	$G_2$ is also SUC-trivial. Now apply Theorem~\ref{l:inclusions}(2).

	(2) For a representation $h$ first pass to the co-representation
	$g\mapsto h(g^{-1})$. This preserves adjoint continuity.
	If an adjoint continuous co-representation is non-trivial,
	choose $g\in G$ and $v\in V$ with $vg\ne v$, and $\psi\in V^*$
	separating these vectors. Then $m_{v,\psi}(g)\ne m_{v,\psi}(e)$,
	whereas $m_{v,\psi}\in m_{\adj}(G)\subseteq\SUC(G)$ by
	Corollary~\ref{c:adjisSUC}, contradicting (1).

	(3) By Theorem~\ref{t:dual} every continuous Asplund
	(co)representation of $G$ is adjoint continuous. Now apply (2).

	(4) By composition with inversion it suffices to consider an
	abstract homomorphism $h\colon G\to\Is(V)$. With the strong
	operator topology $\Is(V)$ is separable. Indeed, evaluation
	on a countable dense subset of $V$ embeds it topologically
	into the second countable space $V^{\N}$, since all operators
	are isometries.

	The group $H_+[0,1]$ is topologically isomorphic to
	$\mathrm{Homeo}_+(\R)$ by restriction to $(0,1)$ and conjugation
	by an increasing homeomorphism $(0,1)\to\R$. Indeed, every
	increasing homeomorphism of $(0,1)$ extends uniquely by fixing
	the endpoints, and on both groups pointwise convergence to a
	group element implies uniform convergence on compact intervals
	by monotonicity. By Rosendal and Solecki
	\cite[Proposition~2 and Theorem~4]{RS}, every homomorphism of
	this group into a separable topological group is continuous.
	Thus for $G=H_+[0,1]$ assertion (3) applies.

	For $G=\Is(\U_1)$, restriction to $G_1$ as in (1) shows that
	$\ker h$ contains $G_1$. Since we have no continuity
	assumption on $h$, we use the \emph{abstract} simplicity of
	$\Is(\U_1)$ proved by K.~Tent and M.~Ziegler
	(\emph{The isometry group of the bounded Urysohn space is simple},
	Bull. Lond. Math. Soc. \textbf{45} (2013), 1026--1030,
	Theorem~1.1). Thus the non-trivial normal subgroup $\ker h$
	equals $G$.

	(5) Take a non-constant uniformly continuous function on $G$
	(such a function necessarily exists by Lemma~\ref{l:diag}).
	Since $\SUC(G)=\{\text{constants}\}$ we get $\SUC(G) \neq \UC(G)$.
	Now Corollary \ref{p:CUSUC} finishes the proof.
\end{proof}

By Theorems \ref{f:usp} and \ref{t:conclusions} we get

\begin{cor} \label{c:SUC-universal}
	Every second countable Hausdorff topological group $G_1$ is
	isomorphic to a topological subgroup of a Polish $\SUC$-trivial
	group $G_2$.
\end{cor}

\begin{thm} \label{t:noMETRICcomp}
	Let $G$ be an Asplund trivial topological group. Then every
	metrizable \emph{dynamical} right topological semigroup
	compactification of $G$ is trivial. If $G$ is a Baire group,
	then every metrizable right topological semigroup compactification
	of $G$ is trivial. In particular, the latter assertion holds for
	$H_+[0,1]$ and $\Is(\U_1)$.
\end{thm}
\begin{proof}
	Let $\g\colon G\to S$ be a metrizable right topological semigroup
	compactification as in Definition~\ref{d:semcomp}(1). The action
	$gx=\g(g)x$ is separately continuous. By density of $\g(G)$,
	continuity of both translations by $\g(e)$ shows that $\g(e)$
	is the identity of $S$. As in Lemma~\ref{l:pu}, the map
	\[
	 S\longrightarrow E(S),\qquad p\longmapsto(x\mapsto px)
	\]
	is an isomorphism of compact right topological semigroups.
	Indeed, it is continuous into $S^S$ by right topologicality.
	Its image is the pointwise closure of the translations by
	$\g(G)$, by compactness and density, and its inverse is evaluation
	at $\g(e)$. Hence $E(S)$ is metrizable.

	Suppose first that the compactification is dynamical, i.e.,
	the action on $S$ is jointly continuous
	(Definition~\ref{d:semcomp}(2)). By Theorem~\ref{t:GMU08}
	(see \cite[Theorem~1.2]{GMU08}), $S$ is Asplund representable.
	The representing co-representation is strongly continuous and
	hence trivial by hypothesis. Since the representing map is an
	equivariant embedding, every point of $S$ is fixed. The orbit
of $\g(e)$ is dense, so $S=\{\g(e)\}$.

If $G$ is Baire, Theorem~\ref{t:myBaire} gives joint continuity
of the action on $S$. Indeed, each translation is uniformly
continuous by compact metrizability, and all orbit maps are
continuous. Now apply the first assertion. Finally, both groups
in the last assertion are Polish and are Asplund trivial by
Theorem~\ref{t:conclusions}(3).
\end{proof}

Metrizability alone does not ensure joint continuity. Indeed, in
the example on p.~\pageref{ex:Asp-sc-group}, the enveloping
semigroup $P=E(X)$ is metrizable since $X$ is countable and
metrizable. The natural homomorphism $G\to P$ is a right
topological semigroup compactification. For $n\geq2$ let
$g_n=(a_n\ b_n)$ and $t_n=(a_1\ a_n)$. Then $g_n\to e$ in $G$
and $t_n\to p$ pointwise, where $p(a_1)=a$ and $p$ fixes all
other points. Yet $(g_nt_n)(a_1)=b_n\to b\ne a$, so the action
on $P$ fails to be jointly continuous. This $G$ is not Asplund
trivial, since it acts non-trivially by permutations of the
unit vectors of $\ell_2(D)$. Each finitely supported vector
has an open stabilizer, so the representation is strongly
continuous by density and isometry.

For an arbitrary topological group $G$, triviality of all metrizable
right topological semigroup compactifications in the sense of
Definition~\ref{d:semcomp}(1) is equivalent to triviality of all
\emph{weakly continuous} co-representations of $G$ on separable
Asplund spaces. Indeed, such a co-representation $h$ on $V$ gives
the standard operator compactification
\[
 j_h\colon G\to\overline{h(G)^{op}}\subseteq\E(V),\qquad
 g\mapsto h(g)^*|_{B_{V^*}}.
\]
It is metrizable by Theorem~\ref{t:metr-W} and is non-trivial
whenever $h$ is non-trivial, since $B_{V^*}$ separates points of
$V$. Conversely, for $\g\colon G\to S$ as in the proof above,
$E(S)$ is metrizable. By Theorems~\ref{t:GMU08} and
\ref{t:Bomba}(2),(b),(c), $S$ admits a proper representation on
a separable Asplund space with a weakly continuous co-representation.
If this co-representation is trivial, the dense orbit again reduces
to a single point.

Thus the remaining question\openquestionintext{q:weak-asplund-trivial}{\S\ref*{s:cor}}{Asplund triviality and weakly continuous co-representations on separable Asplund spaces} for general $G$ is whether triviality
of all strongly continuous Asplund co-representations implies
triviality of all weakly continuous ones on separable Asplund spaces.

\section{Topological 2-transitivity and SUC-amenability}
\label{s:two-transitivity}

We follow, with corrections and additions, Glasner and Megrelishvili,
\href{https://arxiv.org/abs/math/0608575v3}{arXiv:math/0608575v3},
\S14, pp.~46--51. This section was added to the revised version of
\cite{GM-NewAlg08}. We will also apply the results of
Theorem~\ref{t:adj-coeff} to the fixed point problem for affine SUC
systems.

In this section all spaces are nonempty. As before, $G$ is a
topological group and the actions are jointly continuous. Recall that
a compact $G$-flow $X$ is \emph{proximal} if for every $x,y\in X$ the
orbit closure of $(x,y)$ in $X^2$ meets the diagonal $\Delta$.
We will also use SUC-proximality (Definition~\ref{d:SUC-proximal}).

\begin{defn}\label{d:SUC-transitivity}
	Let $\pi\colon G\times X\to X$ be a continuous action.
	\ben
	\item A point $x\in X$ is \emph{transitive} if $Gx$ is dense in
	$X$. Denote the set of these points by $\mathrm{Trans}(X)=X_{tr}$.
	The action is \emph{point transitive} if this set is nonempty.
	\item The action is \emph{topologically transitive} if
	$\{g\in G:gO_1\cap O_2\ne\varnothing\}$ is nonempty for every
	pair of nonempty open subsets $O_1,O_2$ of $X$.
	\item The action is \emph{weakly mixing} if the diagonal action
	on $X^2$ is topologically transitive.
	\item A point $(x_1,x_2)\in X^2$ is \emph{2-transitive} if its
	$G$-orbit is dense in $X^2$. Write
	$\mathrm{Trans}_2(X)=\mathrm{Trans}(X^2)$. If this set is
	nonempty we say that $X$ is \emph{topologically 2-transitive}.
	\item The action is \emph{algebraically 2-transitive} if the
	diagonal action
	\[
	 G\times(X^2\setminus\Delta)\longrightarrow X^2\setminus\Delta
	\]
	is transitive (one orbit).
	\een
\end{defn}

Point transitivity implies topological transitivity. Indeed, if
$gx\in O_1$ and $hx\in O_2$, then $hg^{-1}O_1$ meets $O_2$.
Conversely, suppose that $X$ is compact metrizable and the action is
topologically transitive. For a countable base of nonempty open sets
$O_n$ we have
\[
 \mathrm{Trans}(X)=\bigcap_{n\in\N}\bigcup_{g\in G}g^{-1}O_n.
\]
Each union is open and dense. By the Baire theorem $\mathrm{Trans}(X)$
is a dense $G_\delta$-subset, clearly $G$-invariant. Applying this to
$X^2$ we see that for compact metrizable $X$ weak mixing is equivalent
to $\mathrm{Trans}_2(X)\ne\varnothing$. Whenever the latter set is
nonempty it contains a dense orbit. If $a\in X$ is isolated, such an
orbit must pass through $(a,a)$ and hence lies in the closed diagonal.
In this case $X$ is a singleton.

Recall that $G$ has the \emph{SUC-fpp}\index{SUC-fpp} (is
\emph{SUC-extremely amenable}) if every compact SUC $G$-system has a
fixed point \cite[Definition~11.1 and Lemma~11.2]{GM-NewAlg08}. This
is equivalent to the triviality of every minimal compact SUC
$G$-system and also to the SUC-triviality of the universal minimal
flow $M(G)$. Indeed, every compact SUC system contains a minimal
subsystem, again SUC by Lemma~\ref{l:SUC}(2). Every minimal SUC flow
is a factor of $M(G)$. Conversely, every SUC compactification of
$M(G)$ is onto by compactness and its image is minimal. Now use
Definition~\ref{d:SUC}(3),(4).

\begin{prop} \label{p:top2trans}
	Let $\pi\colon G\times X\to X$ be a continuous weakly mixing
	action. Suppose that $Gc_0$ is dense in $X$ and the orbit map
	$G\to Gc_0$ is open. Then every two points of $X$ are
	\emph{SUC-proximal}, with the same $c_0$ for all pairs.
	In particular, $X$ is \emph{SUC-trivial}.
\end{prop}
\begin{proof}
	Let $a,b\in X$. Take open neighborhoods $V_1,V_2$ of $a,b$,
	respectively, and a neighborhood $W$ of $e$ in $G$. Choose an
	open neighborhood $U$ of $e$ with $U^{-1}U\subseteq W$. By
	openness of the orbit map there is an open subset $O$ of $X$
	such that $O\cap Gc_0=Uc_0$. By weak mixing, for some $g\in G$
	the set $g(O\times O)$ meets $V_1\times V_2$. Both open sets
	$O\cap g^{-1}V_i$ meet the dense orbit. Choose
	$u_ic_0\in O\cap g^{-1}V_i$ with $u_i\in U$, $i=1,2$.
	Putting $h=gu_1$ and $s=u_1^{-1}u_2$, we get
	\begin{equation} \label{eq:inMix}
	 s\in W,\qquad hc_0\in V_1,\qquad hsc_0\in V_2.
	\end{equation}
	Direct the triples $(V_1,V_2,W)$ by reverse inclusion in each
	coordinate. The choices in \eqref{eq:inMix} give nets with
	$s_i\to e$, $h_ic_0\to a$ and $h_is_ic_0\to b$.
	Apply Lemma~\ref{qle-proximal}.
\end{proof}

The density of $(Gc_0\times Gc_0)\cap\mathrm{Trans}_2(X)$ assumed
in Proposition~14.2 of \href{https://arxiv.org/abs/math/0608575v3}{the revised
version (v3)} of \cite{GM-NewAlg08} implies weak mixing. The
following example shows that we can dispense with this density
assumption even for compact metrizable minimal flows.

Let $X=\{0,1\}^{\mathbb Z}$ with addition modulo $2$, $D$ its dense
subgroup of elements of finite support with the induced topology, and
$T$ the bilateral shift. Let $G=D\rtimes\mathbb Z$ act by
$(d,n)x=d+T^nx$, where $\mathbb Z$ is discrete. The action is
continuous and minimal, since every $D$-orbit is dense. The orbit map
at $0$ is the open projection onto $D$. The diagonal shift is
topologically mixing, since after a sufficiently large shift the
finite coordinate restrictions of two basic open rectangles are
disjoint. Hence $X$ is weakly mixing. If $G\to Gx$ is open, then
$Dx$ is relatively open in $Gx$ and so $Gx=Dx$, since every other
$D$-orbit in $Gx$ would be dense there. For $y,z\in Dx$ the number
$k$ of coordinates where they differ is finite and is preserved by
$G$. Their orbit misses the open set of pairs differing at $k+1$
prescribed coordinates. Thus $(Gx\times Gx)\cap\mathrm{Trans}_2(X)$
is empty for every such $x$.

SUC-triviality of an individual $G$-space in
Proposition~\ref{p:top2trans} does not imply the SUC-fpp for $G$.
Indeed, take $G=H(\T)$ with the compact-open topology and $X=\T$.
Rotations give a continuous section of the orbit map and the orbit map
is open. The off-diagonal is one dense orbit. Thus $\T$ is SUC-trivial
(see also Remark~\ref{r:epic}(2)). But $H_+(\T)$ is open, since
preserving the cyclic order of a fixed triple is an open condition.
The orientation homomorphism onto $\mathbb Z_2$ gives a finite
equicontinuous $G$-space without a fixed point.

\begin{thm} \label{t:GeneralCor}
	Let $G$ be a Polish topological group such that $M(G)$ is
	metrizable and proximal. Then $M(G)$ is \emph{SUC-trivial}
	and $G$ has the \emph{SUC-fpp}.
\end{thm}
\begin{proof}
	Every minimal proximal flow is weakly mixing
	\cite[Ch.~II, Corollary~2.2]{Gl-book}. By Ben Yaacov, Melleray
	and Tsankov \cite[Theorems~1.1 and~1.2]{BMT17}, $M(G)$ has a
	comeagre orbit $Gc_0$ and can be identified with the completion
	of the coset space $G/St(c_0)$. In particular, $Gc_0$ is a dense
	$G_\delta$ and $G\to Gc_0$ is open (see also Effros's theorem,
	Fact~\ref{f:Effros}). Apply Proposition~\ref{p:top2trans} and the
	characterization of the SUC-fpp above.
\end{proof}

\begin{cor} \label{c:H(C)}
	Let $G=H(C)$ be the Polish homeomorphism group of the Cantor set
	$C$ with the compact-open topology. Then $M(G)$ is
	\emph{SUC-trivial} and $G$ has the \emph{SUC-fpp}.
\end{cor}
\begin{proof}
	By Glasner and Weiss \cite[Theorems~1.3(iv) and~6.1]{GW4},
	$M(H(C))$ is the space of maximal chains of closed subsets of
	$C$ and is proximal. It is metrizable as a subspace of the
	iterated hyperspace of $C$. Apply Theorem~\ref{t:GeneralCor}.
\end{proof}

This gives a corrected proof of \cite[Theorem~13.8]{GM-NewAlg08}.
See also Remark~14.5 in the revised version (v3) of \cite{GM-NewAlg08}.

\begin{cor} \label{c:Aut}
	Let $\Q_\circ=\Q/\mathbb Z\subset\T$ be the rational circle and
	$G=\Aut(\Q_\circ)$ the group of circular order preserving
	permutations with the topology of pointwise convergence on the
	discrete set $\Q_\circ$. Then $M(G)$ is \emph{SUC-trivial} and
	$G$ has the \emph{SUC-fpp}.
\end{cor}
\begin{proof}
	The group is Polish, being a closed subgroup of the permutation
	group of a countable set. The circular order is ultrahomogeneous.
	Indeed, match the intervening rational arcs by order isomorphisms.
	By \cite[Theorems~4.3, 4.9 and~5.2, arXiv v4]{GM-UltraHom19},
	$M(G)\cong\Sp(\T;\Q_\circ)$, obtained by splitting the rational
	points of the circle, is metrizable and proximal. Apply
	Theorem~\ref{t:GeneralCor}. See also Corollary~\ref{c:examples}
	and Remark~\ref{R:Factors}.
\end{proof}

If $X$ has no isolated points and the action is algebraically
2-transitive, the off-diagonal is one dense orbit, so $X$ is weakly
mixing (see also Lemma~\ref{l:2tr-wm}). To apply
Proposition~\ref{p:top2trans} one still needs openness of the orbit
map. This holds if $G$ and $X$ are Polish, by Fact~\ref{f:Effros}.

For the Cantor set a prescribed bijection between two pairs of
distinct points extends to a homeomorphism by using clopen partitions.
On $\T$ even $H_+(\T)$ acts algebraically 2-transitively, by matching
the two complementary arcs. In both cases the natural flow is
SUC-trivial by Proposition~\ref{p:top2trans}.

For the Hilbert cube $Q=I^{\N}$ the pair of constant sequences
$(1/3,1/3,\ldots)$ and $(2/3,2/3,\ldots)$ has dense orbit in $Q^2$
already under the coordinatewise action of $H(I)^{\N}$. Indeed, in
each coordinate we can send $1/3,2/3$ to any two distinct interior
points of $I$. The orbit maps of $H(Q)$ are open by
Lemma~\ref{l:CubesH}. Thus the natural $H(Q)$-flow $Q$ is
SUC-trivial by Proposition~\ref{p:top2trans}.

\begin{cor} \label{c:SUC-circle}
	The Polish group $G=H_+(\T)$ of orientation preserving
	homeomorphisms of the circle has the \emph{SUC-fpp} but is not
	extremely amenable.
\end{cor}
\begin{proof}
	By Pestov \cite[Theorem~6.6]{Pest-old}, $M(G)=\T$ with its
	natural action (see Example~\ref{ex:GrAmb-circle}). This flow
	is SUC-trivial by the preceding discussion and has no fixed point.
\end{proof}

The following result extends both assertions of Proposition~\ref{hom}.

\begin{thm} \label{t:stronger}
	Let $X$ be a compact $G$-space with a transitive point $x_0\in X$.
	Suppose that the orbit map $G\to Gx_0$ is open.
	\ben
	\item If $x_0\in\SUC_X$, in particular if $X$ is SUC, then $X$
	is AE and $\mathrm{Eq}(X)=\mathrm{Trans}(X)$.
	\item If $X$ is minimal, then
	\[
	 \AP(X)=\SUC(X)=
	 \{f\in C(X):g\mapsto f(gx_0)\ \text{belongs to }\LUC(G)\}.
	\]
	In particular, a minimal SUC system satisfying the above
	hypotheses is equicontinuous.
	\een
\end{thm}
\begin{proof}
	(1) For every entourage $\eps$ of $X$, choose a neighborhood $U$
	of $e$ with $(gux_0,gx_0)\in\eps$ for every $g\in G$ and $u\in U$.
	Since $Ux_0$ is a neighborhood of $x_0$ in $Gx_0$, the point
	$x_0$ is a point of equicontinuity in $Gx_0$, hence also in $X$
	by Lemma~\ref{l:LE}(1).

	For every entourage $\eps$ there is now an open neighborhood
	$O$ of $x_0$ with $gO\times gO\subseteq\eps$ for every $g\in G$.
	Indeed, first take a symmetric $\delta$ with
	$\delta\circ\delta\subseteq\eps$. If $x$ is transitive, choose
	$h$ with $hx\in O$. Then $h^{-1}O$ is a neighborhood of $x$
	all of whose translates are $\eps$-small. Conversely, let
	$x\in\mathrm{Eq}(X)$ and $y\in X$. Choose $h$ with $hx_0$ so
	close to $x$ that $(gx,ghx_0)\in\delta$ for all $g\in G$.
	By density choose $g$ with $(ghx_0,y)\in\delta$. Thus
	$(gx,y)\in\eps$, proving transitivity of $x$. See also
	\cite[Lemma~9.2(3)--(5), p.~257]{GM-hns06}. Since $Gx_0$ is
	dense, $X$ is AE.

	(2) The first two inclusions follow from
	Theorem~\ref{l:inclusions}(1) and Lemma~\ref{l:SUC}(4).
	For the converse let $f\in C(X)$ with $g\mapsto f(gx_0)$ left
	uniformly continuous. Consider the $G$-invariant pseudometric
	\[
	 \rho_f(x,y)=\sup_{g\in G}|f(gx)-f(gy)|.
	\]
	For $\eps>0$ choose an open neighborhood $U$ of $e$ such that
	$|f(gux_0)-f(gx_0)|<\eps/3$ for every $g\in G$, $u\in U$.
	Take $O$ open in $X$ with $O\cap Gx_0=Ux_0$. For each fixed
	$g$, continuity and density give
	$|f(gy)-f(gx_0)|\leq\eps/3$ for all $y\in O$. Hence
	$\operatorname{diam}_{\rho_f}(O)\leq2\eps/3$. The translates of
	$O$ have the same diameter and cover $X$ by minimality. Thus
	$fG$ is equicontinuous and uniformly bounded, hence relatively
	norm compact by the Ascoli theorem. So $f\in\AP(X)$. If $X$ is
	also SUC, use Lemma~\ref{p:qLE}(2) or apply (1).
\end{proof}

Both hypotheses have a role here. Give $H_+(\T)$ the discrete
topology. The natural action is minimal and weakly mixing, and $\T$
is SUC by Remark~\ref{r:abelian}. But the orbit maps are not open.
Any pair of distinct points, however close, can be sent to any fixed
pair of distinct points. Thus there are no points of equicontinuity
and only constant AP functions. This also illustrates the openness
assumption in Proposition~\ref{p:top2trans}. For the role of minimality
in (2), let $\mathbb Z$ act by translations on its one-point
compactification. The orbit map at $0$ is open onto the dense orbit.
The indicator of $\{0\}$ is SUC, but its distinct translates have
mutual norm distance one.

For a Polish group $G$ with metrizable $M(G)$ it follows that
$\SUC(X)=\AP(X)$ for \emph{every} minimal compact $G$-system $X$.
Indeed, apply Theorem~\ref{t:stronger}(2) first to $M(G)$, using
\cite[Theorems~1.1 and~1.2]{BMT17}. For a factor map $q\colon M(G)\to X$,
the pullback of any SUC function is SUC and $q^*$ is an equivariant
linear isometry. Thus relative norm compactness of the orbit of
$f\circ q$ implies that of $f$. Compare also
\cite[Proposition~14.1 and Corollary~14.2]{AKL} on generic points.
If $M(G)$ is proximal, all its equicontinuous factors are trivial.
This gives another proof of Theorem~\ref{t:GeneralCor}.

\subsection*{Affine SUC-compactifications and invariant means}

\begin{remark} \label{r:SUC-amenability}
	While the SUC-fpp expresses extreme amenability in the class of
	SUC flows, we say that $G$ is \emph{SUC-amenable}%
	\index{SUC-amenability} if every nonempty compact affine SUC
$G$-system $Q$ has a fixed point (see Remark~14.9 in the revised
version (v3) of \cite{GM-NewAlg08}). Here $Q$ is a compact convex subset of a locally convex
	space and the action is jointly continuous and affine.
	Equivalently, each such $Q$ contains an equicontinuous compact
	$G$-subsystem by Proposition~\ref{prop-fp}(1),(4), see
	\cite[Proposition~2.1]{GM-fixp12}. For SIN groups SUC-amenability
	and amenability coincide by Remark~\ref{r:abelian}.
\end{remark}

Recall that $M(V)$ denotes the state space of a unital function
space $V$ with the weak star topology. We write $(L_gf)(t)=f(gt)$
and $m(f,\mu)(g)=\mu(L_gf)$.

\begin{lem} \label{l:aff-SUC-state}
	Let $V$ be a closed unital left translation invariant linear
	subspace of $\RUC(G)$. Then
	\[
	 M(V)\text{ is a SUC }G\text{-system}
	 \quad\Longleftrightarrow\quad V\subseteq m_{\adj}(G).
	\]
\end{lem}
\begin{proof}
	By Proposition~\ref{bar}(1), $M(V)$ is a compact affine
	$G$-system with jointly continuous action
	$(g\mu)(f)=\mu(L_gf)$. Since finitely many evaluations determine
	a basic entourage of $M(V)$, Definition~\ref{d:SUC}(2) gives
	\[
	 \mu\in\SUC_{M(V)}\quad\Longleftrightarrow\quad
	 m(f,\mu)\in\UC(G)\quad\forall f\in V.
	\]
	By Lemma~\ref{l:prop}(2), $m(f,M(V))=Q_f$. Thus $M(V)$ is SUC
	iff $Q_f\subseteq\UC(G)$ for every $f\in V$. Now apply
	Theorem~\ref{t:adj-coeff}, (4)$\Leftrightarrow$(1).
\end{proof}

\begin{prop} \label{p:aff-SUC-coeff}
	Let $E=m_{\adj}(G)$.
	\ben
	\item $E$ consists precisely of the functions $f(g)=F(gq)$,
	where $q\in Q$, $Q$ is a compact affine SUC $G$-system and
	$F\in\mathrm A(Q)$ is continuous and affine.
	\item The canonical map $\delta_E\colon G\to M(E)$ is the maximal
	affine SUC-compactification of $G$.
	\een
\end{prop}
\begin{proof}
	(1) Given $Q$ and $q$ as above, put
	$Q_q=\overline{\operatorname{co}}(Gq)\subseteq Q$. This is a
	compact affine SUC subsystem by Lemma~\ref{l:SUC}(2).
	By Lemma~\ref{aff-descr} and Proposition~\ref{bar}(1), the affine
	compactification $g\mapsto gq$ of $G$ in $Q_q$ corresponds to
	\[
	 V_q=\{g\mapsto F(gq):F\in\mathrm A(Q_q)\},
	 \qquad Q_q\cong M(V_q).
	\]
	By Lemma~\ref{l:aff-SUC-state}, $V_q\subseteq E$. For
	$F\in\mathrm A(Q)$, restrict $F$ to $Q_q$ to get $f\in V_q$.

	Conversely, $E$ is closed, unital and left translation invariant
	by Theorem~\ref{t:adj-coeff}. Thus $M(E)$ is SUC by
	Lemma~\ref{l:aff-SUC-state}. For $f\in E$ take $q=\delta_e\in M(E)$
	and $F(\mu)=\mu(f)$. Then $F(gq)=f(g)$.

	(2) By the order preserving correspondence of
	Proposition~\ref{bar}(1), the inclusion $V_q\subseteq E$ gives
	a continuous affine $G$-surjection $\beta_q\colon M(E)\to Q_q$
	with $\beta_q(\delta_g)=gq$. For any affine SUC-compactification
	$\alpha\colon G\to Q$ take $q=\alpha(e)$. Then $Q_q=Q$ and
	$\beta_q\circ\delta_E=\alpha$.
\end{proof}

\begin{samepage}
\begin{thm} \label{t:SUC-mean}
	For every topological group $G$ the following conditions are
	equivalent.
	\ben
	\item $G$ is SUC-amenable.
	\item The linear space $m_{\adj}(G)$ is left amenable.
	\item $M(m_{\adj}(G))$ contains a $G$-fixed point.
	\een
If $G$ is a $k$-space or a SIN group, these are also
	equivalent to left amenability of $\SUC(G)$.
\end{thm}
\end{samepage}
\begin{proof}
	Put $E=m_{\adj}(G)$. A mean $\mu$ on $E$ is a fixed point of
	$M(E)$ iff $\mu(L_gf)=\mu(f)$ for every $g\in G$, $f\in E$.
	This gives (2)$\Leftrightarrow$(3). By
	Lemma~\ref{l:aff-SUC-state}, $M(E)$ is a compact affine SUC
	system. This proves (1)$\Rightarrow$(3).

	For (3)$\Rightarrow$(1) let $\mu\in M(E)$ be fixed. Given a
	compact affine SUC $G$-system $Q$, choose $q\in Q$. The $G$-map
	$\beta_q$ in the proof of Proposition~\ref{p:aff-SUC-coeff}
	sends $\mu$ to a fixed point in $\overline{\operatorname{co}}(Gq)
	\subseteq Q$. The last assertion follows from
	Corollary~\ref{c:adj-SIN}(1),(2).
\end{proof}

For every $G$, a left invariant mean on $\SUC(G)$ restricts to one
on $m_{\adj}(G)$. On the other hand, Lemma~\ref{l:aff-SUC-state}
and Lemma~\ref{p:qLE} give
\[
 P(G^{\SUC})=M(\SUC(G))\text{ is SUC}
 \quad\Longleftrightarrow\quad m_{\adj}(G)=\SUC(G).
\]
Theorem~\ref{t:adj-proper-SUC} shows that this equality can fail.
For $G$ a $k$-space, $P(X)$ is SUC for every compact SUC
$G$-system $X$ by Corollary~\ref{c:adj-SIN}(1).

\begin{ex} \label{e:SUC-pairs}
	For the group $H$ of Example~\ref{e:adj-product} the compact
	metrizable $H$-system $X=\{-1,1\}^{\N}$ with $(hx)_i=x_{h^{-1}i}$
is SUC but $P(X)$ is not. Indeed, each $h^{-1}i$ is locally
constant in $h$, giving joint continuity, and the two sign
classes of $x$ give an open stabilizer. For the measure $\mu$
and $F(x)=x_1x_2$ of Example~\ref{e:adj-product}, the function
$h\mapsto(h\mu)(F)=q(h)$ is not left uniformly continuous.
Thus $\mu$ is not a SUC point. Compare Theorem~\ref{t:LE-adj}(2)
for LE systems.
\end{ex}

\subsection*{Two classes of SUC-amenable Polish groups}

\begin{prop} \label{t:SUC-amenable}
	Let $G$ be a Polish group with metrizable $M(G)$. Then $G$ is
	SUC-amenable and $\SUC(G)$ is left amenable.
\end{prop}
\begin{proof}
	Let $Q$ be a compact affine SUC $G$-system and choose a minimal
	compact $G$-subsystem $X$ of $Q$. It is SUC by Lemma~\ref{l:SUC}(2).
	By the consequence of Theorem~\ref{t:stronger} proved above,
	$C(X)=\SUC(X)=\AP(X)$. Thus $X$ is equicontinuous, so $Q$ has
	a fixed point by Proposition~\ref{prop-fp}. Now apply
	Theorem~\ref{t:SUC-mean}.
\end{proof}

\begin{prop} \label{p:Ibarl}
	Every Roelcke precompact Polish group $G$ is SUC-amenable and
	$\SUC(G)$ is left amenable.
\end{prop}
\begin{proof}
	By Ibarluc\'ia \cite[Theorem~2.9]{Ibar},
	$\SUC(G)=\Asp(G)=\WAP(G)$. Hence Corollary~\ref{Ryll-wap} and
	Theorem~\ref{t:SUC-mean} give both assertions.
Moreover, every minimal compact SUC $G$-system $X$ is equicontinuous.
Indeed, evaluation along a dense orbit embeds $C(X)$ isometrically
and equivariantly in $\SUC(G)=\WAP(G)$, so $X$ is WAP. Apply
\cite[Corollary~6.11]{Me-FRepres03}.
\end{proof}

\begin{remark} \label{r:2subcl}
	The two classes in Propositions~\ref{t:SUC-amenable}
	and~\ref{p:Ibarl} are incomparable. By Pestov \cite{Pe-nbook}
	(see also \href{https://arxiv.org/abs/math/0004010}{arXiv:math/0004010},
	Theorem~4.11), $G=\Is(\U)$ is extremely amenable, so $M(G)$ is
	a singleton. For $x\in\U$ put $U=\{u\in G:d(ux,x)<1\}$.
	For $g\in UkU$ we have $d(gx,x)<2+d(kx,x)$. Since $Gx=\U$ is
	unbounded, $G$ is not Roelcke precompact.

	For Roelcke precompact Polish groups with nonmetrizable $M(G)$,
	answering \cite[Question~1.5]{MTT}, see
	\cite[Corollary~1.3]{EHN} (a closed oligomorphic group) and
	\cite[Corollary~24 and \S4.1]{Kwiat} (homeomorphism groups of
	generalized Wa\.zewski dendrites with infinitely many orders of
	branch points).

	In either class every minimal compact SUC system is
	equicontinuous by the proofs above. Thus within either class
	the SUC-fpp is equivalent to minimal almost periodicity of $G$.
	Indeed, a nontrivial continuous homomorphism into a compact group
	gives a nontrivial minimal equicontinuous action on the closure
	of its image by translations. Conversely, for a nontrivial
	minimal equicontinuous flow the closure of the acting group in
	the compact-open topology is a nontrivial compact group by
	Ascoli (take limits also of the inverses).
\end{remark}

\begin{remark} \label{r:EXAMPLE}
	There are nonamenable Polish groups with metrizable $M(G)$ which
	are SUC-amenable and fail the SUC-fpp. Take
	$G=H_+(\T)\times K$, where $K$ is a nontrivial compact metrizable
	group. For any topological group $H$ and compact group $K$,
	$M(H\times K)\cong M(H)\times K$. Indeed, this product is minimal
	and maps onto any minimal $(H\times K)$-flow $X$ by
	$(z,k)\mapsto kq(z)$, where $q\colon M(H)\to X$ is an $H$-map
	onto a minimal $H$-subsystem.
	See also Basso and Zucker \cite{BZ} for a more general result.

	Hence $M(G)\cong\T\times K$, and $G$ is SUC-amenable by
	Proposition~\ref{t:SUC-amenable}. On $\T$ an invariant probability
	measure would have to be normalized Lebesgue measure by rotation
	invariance, while $H_+(\T)$ can change the length of an arc.
	Thus $G$ is nonamenable. The equicontinuous $G$-space $K$ has no
	fixed point, so $G$ fails the SUC-fpp.
\end{remark}

\sk
\section{An application to minimal topological groups} \label{s:minimal-groups}

Recall that a Hausdorff topological group is \emph{minimal} if it
admits no strictly coarser Hausdorff group topology. For a survey
of minimal topological groups see \cite{DM-survey13}.

Following \cite{Me-allmin08}, we use SUC-small sets and Banach
representations to show that every Hausdorff topological group is
a group retract of a minimal topological group. This proves a
conjecture of Pestov (1983) and answers two questions of
Arhangel'skii concerning quotients and closed subgroups of minimal
groups (see \cite[p.~2106]{Me-allmin08}).

Let $\omega\colon V\times W\to\R$ be a continuous bilinear mapping
on normed spaces $V,W$. A \emph{continuous co-birepresentation}
of $G$ in $\omega$ is a pair consisting of a continuous
co-representation $h_1\colon G\to\Is(V)$ and a continuous
representation $h_2\colon G\to\Is(W)$ such that $\omega$ is
$G$-compatible (Definition~\ref{d:small}), that is,
\[
 \omega(vg,w)=\omega(v,gw)\qquad(v\in V,\ w\in W,\ g\in G).
\]
For every $v\in V$ and $w\in W$ we have the corresponding
\emph{matrix coefficient}
\[
 m_{v,w}\colon G\to\R,\qquad m_{v,w}(g)=\omega(vg,w)=\omega(v,gw).
\]

The following result completes the proof of Theorem~\ref{t:matrix}(2).

\begin{thm} \label{t:UC-birep}
	\cite[Theorem~5.10]{Me-allmin08}
	Let $G$ be a topological group and $f\colon G\to\R$ a function.
	The following conditions are equivalent.
	\ben
	\item $f\in\UC(G)$.
	\item $f=m_{v,\psi}$ for some continuous co-birepresentation
	of $G$ in a continuous bilinear mapping
	$\omega\colon V\times W\to\R$ with Banach spaces $V,W$.
	\een
	Moreover, in (2) one can assume that $W$ is a closed
	$G$-invariant subspace of $V^*$ and that $\omega$ is the
	restriction of the canonical pairing
	$\lan\, ,\,\ran\colon V\times V^*\to\R$.
\end{thm}
\begin{proof}
(2) $\Rightarrow$ (1). As in Lemma~\ref{l:mat}, for $c=\|\omega\|$
and $g,u\in G$ we have
	\begin{align*}
	 |f(gu)-f(g)|&=|\omega(vg,u\psi-\psi)|
	 \leq c\|v\|\|u\psi-\psi\|,\\
	 |f(ug)-f(g)|&=|\omega(vu-v,g\psi)|
	 \leq c\|\psi\|\|vu-v\|.
	\end{align*}
	Also $|f(g)|\leq c\|v\|\|\psi\|$. Hence $f\in\UC(G)$.

(1) $\Rightarrow$ (2). Apply \eqref{eq:SUC-cyclic} to $f\in\UC(G)$.
For $z=f_\sharp(e)$ we have
\[
 \|uz-z\|_\infty=\sup_{g\in G}|f(gu)-f(g)|\longrightarrow0
 \qquad(u\to e).
\]
Thus $FG$ is SUC-small at $\delta_z$, and
\eqref{eq:SUC-interpolation} gives $\|u\psi-\psi\|\to0$ for
$\psi=j^*\delta_z$. Since the dual operators are isometries,
the action is norm continuous on
$W=\overline{\operatorname{sp}}^{\|\cdot\|}(G\psi)\subseteq V^*$.
The canonical pairing restricted to $V\times W$ now gives the
required co-birepresentation, with $f(g)=\lan vg,\psi\ran$.
\end{proof}

Compare the proof of Theorem~\ref{t:matSUC}. For $f\in\UC(G)$
we use the SUC-smallness of $FG$ at the distinguished point $z$
of $X_f$. For $f\in\SUC(G)$ the set $FG$ is SUC-small at every
point of $X_f$. This explains the difference between assertions
(2) and (3) of Theorem~\ref{t:matrix}.

\medskip
\noindent\textbf{Strong dualities and birepresentations.}
Recall \cite[Definition~3.2]{Me-allmin08} that a continuous bilinear
mapping $\omega\colon E\times F\to\R$ is a \emph{strong duality}
if for every norm-unbounded sequence $(x_n)$ in $E$ the set
$\{\omega(x_n,y):n\in\N,\ y\in B_F\}$ is unbounded in $\R$,
and similarly for every norm-unbounded sequence $(y_n)$ in $F$
the set $\{\omega(x,y_n):n\in\N,\ x\in B_E\}$ is unbounded in $\R$.
In particular, this holds whenever
\begin{equation*} \tag{*} \label{eq:strong-norming}
 \|x\|=\sup_{y\in B_F}|\omega(x,y)|,\qquad
 \|y\|=\sup_{x\in B_E}|\omega(x,y)|.
\end{equation*}

A \emph{continuous birepresentation} of $G$ in $\omega$ is a pair
of continuous representations $h_1\colon G\to\Is(E)$ and
$h_2\colon G\to\Is(F)$ such that
$\omega(gx,gy)=\omega(x,y)$. Every continuous co-birepresentation
determines a continuous birepresentation by replacing the right
action on $E$ by the left action $gx=xg^{-1}$.

A continuous birepresentation is \emph{t-exact} if there is no
strictly coarser group topology on $G$, even a non-Hausdorff one,
for which both representations remain continuous
\cite[Definition~4.3]{Me-allmin08}.

\begin{thm} \label{t:minimal-retract}
	\cite[Theorem~7.2]{Me-allmin08}
	Every Hausdorff topological group $G$ is a group retract of
	a minimal topological group.
\end{thm}
\begin{proof}
\SUCstep{Separating the identity from closed subsets.}\label{step:minimal-separate}
	The algebra $\UC(G)$ separates points and closed subsets of
	$G$, since the Roelcke uniformity is compatible with the
	topology of $G$ (see Lemma~\ref{l:diag} and
	\cite[Lemma~2.1]{Me-allmin08}). Choose a family $S\subseteq\UC(G)$
	such that for every neighborhood $U$ of $e$ in $G$ some $f\in S$
	satisfies
	\[
	 f(e)=1,\qquad f(g)=0\quad(g\in G\setminus U).
	\]
	For each $f\in S$, by Theorem~\ref{t:UC-birep} there exist a
	continuous co-representation of $G$ on a Banach space $V_f$,
	a vector $v_f\in V_f$ and a norm $G$-continuous vector
	$\psi_f\in V_f^*$ such that $f(g)=\lan v_fg,\psi_f\ran$.

\SUCstep{A single co-representation.}
	Consider the Banach space
	\[
	 V=\left(\bigoplus_{f\in S}V_f\right)_{\ell_2}
	\]
	with the coordinatewise right action of $G$. This gives a
	continuous co-representation on $V$. Indeed, the vectors of
	finite support are $G$-continuous and dense in $V$, and the
	operators are isometries.

	Identify $V_f$ with its canonical copy in $V$ and $V_f^*$ with
	its copy in $V^*$ under the adjoint of the coordinate projection.
	These embeddings are isometric $G$-maps. In particular, each
	$\psi_f$ remains norm $G$-continuous in $V^*$ and we still have
	$f(g)=\lan v_fg,\psi_f\ran$. Put
	\[
	 F=\overline{\operatorname{sp}}^{\|\cdot\|}
	 \left(\bigcup_{f\in S}G\psi_f\right)\subseteq V^*.
	\]
	As in the proof of Theorem~\ref{t:UC-birep}, the dual action
	restricted to $F$ defines a continuous representation of $G$
	on the Banach space $F$.

\SUCstep{Passing to a strong duality.}
	Consider the natural linear contraction
	\[
	 J\colon V\to F^*,\qquad J(v)(y)=\lan v,y\ran,
	 \qquad E=\overline{J(V)}^{\|\cdot\|}\subseteq F^*.
	\]
	For the natural right action on $F^*$ we have
	\[
	 (J(v)g)(y)=J(v)(gy)=\lan v,gy\ran
	 =\lan vg,y\ran=J(vg)(y).
	\]
	Hence $E$ is $G$-invariant. Since
	$\|J(v)g-J(v)\|\leq\|vg-v\|$, every member of $J(V)$ is
	$G$-continuous. By density and isometricity we obtain a
	continuous co-representation on $E$.

	We claim that the restriction of the canonical pairing
	$\omega\colon E\times F\to\R$, $\omega(x,y)=x(y)$, satisfies
	\eqref{eq:strong-norming}. The first equality follows from
	$E\subseteq F^*$. For the second, since $J(B_V)\subseteq B_E$,
	for every $y\in F$ we have
	\[
	 \|y\|=\sup_{v\in B_V}|\lan v,y\ran|
	 =\sup_{v\in B_V}|\omega(J(v),y)|
	 \leq\sup_{x\in B_E}|\omega(x,y)|\leq\|y\|.
	\]
	Thus $\omega$ is a strong duality. Moreover, for every $f\in S$,
	\begin{equation*} \tag{**} \label{eq:separating-coeff}
	 f(g)=\omega(J(v_f)g,\psi_f)=\omega(J(v_f),g\psi_f).
	\end{equation*}

\SUCstep{A t-exact birepresentation.}
	Replacing the right action on $E$ by the left action
	$gx=xg^{-1}$, we obtain a continuous birepresentation of $G$
	in $\omega$. Indeed,
	\[
	 \omega(gx,gy)=\omega(xg^{-1},gy)=\omega(x,y).
	\]
	Let $\tau'\subseteq\tau$ be a coarser group topology on $G$
	for which both representations remain continuous. By
	\eqref{eq:separating-coeff}, every member of $S$ is
	$\tau'$-continuous. Given a $\tau$-neighborhood $U$ of $e$,
choose $f\in S$ as in Step~\ref{step:minimal-separate}. Then
	\[
	 e\in f^{-1}\left(\tfrac12,\tfrac32\right)\subseteq U.
	\]
	The middle set is $\tau'$-open. Hence $\tau\subseteq\tau'$,
	proving that $\tau=\tau'$. Thus the birepresentation is
	t-exact (compare \cite[Theorem~7.1]{Me-allmin08}).

	\SUCstep{The associated minimal group.}
	Consider the generalized Heisenberg group $H(\omega)$ of
	$\omega$ (see \cite[Definition~3.1]{Me-allmin08}). As a
	topological space it is the product $\R\times E\times F$,
	with group operation
	\[
	 (a,x,y)(b,u,v)=(a+b+\omega(u,y),x+u,y+v).
	\]
	The multiplicative group $\R_+$ of positive reals acts
	continuously on $H(\omega)$ by automorphisms
	\[
	 \alpha_t(a,x,y)=(ta,tx,y).
	\]
	Put
	\[
	 H_+(\omega)=H(\omega)\rtimes_\alpha\R_+.
	\]
	By $G$-invariance of $\omega$, the maps
	$(a,x,y)\mapsto(a,gx,gy)$ are automorphisms of $H(\omega)$.
	They commute with the action of $\R_+$. Thus we obtain a
	continuous action of $G$ by automorphisms on $H_+(\omega)$,
	\[
	 \pi(g,(a,x,y,t))=(a,gx,gy,t).
	\]
	Finally, consider the topological semidirect product
	\[
	 M=H_+(\omega)\rtimes_\pi G.
	\]
	Since $\omega$ is a strong duality and the birepresentation
	is t-exact, $M$ is minimal by \cite[Theorem~A.11]{Me-allmin08}.
	The natural projection $p\colon M\to G$ is a continuous group
	retraction, as required.
\end{proof}

\subsection*{Exercises}

\begin{exer}\label{ex:SUC-binary}
Let $S(\N)$ with the topology of pointwise convergence act on
$X=\{0,1\}^{\N}$ by $(gx)(i)=x(g^{-1}i)$.
\ben
\item Show that $Eq_X=\emptyset$ and that $LE_X=\SUC_X$ consists
precisely of the eventually constant sequences.
\item Show that every two points of $X$ are SUC-proximal, with
the same $x_0$ for all pairs. Deduce that $\SUC_X$ is dense
in $X$ whereas $\SUC(X)$ consists only of constants.
\een
\end{exer}

\begin{exer}\label{ex:SUC-partitions}
Give the same permutation group the finer topology of
Example~\ref{e:adj-product}. Show that every convergent sequence
is eventually constant and every compact subset is finite.
Deduce that this group is nondiscrete and is not a $k$-space.
Compare Corollary~\ref{c:adj-SIN}(1) and Example~\ref{e:SUC-pairs}.
\end{exer}

\begin{exer}\label{ex:SUC-normal}
Let $N$ be a closed normal SUC-trivial subgroup of $G$.
Show that every compact SUC $G$-system is a SUC $G/N$-system
via the quotient map and that pullback gives an isometric
algebra isomorphism $\SUC(G/N)\simeq\SUC(G)$.
Deduce that for every compact group $K$,
\[
 \SUC(H_+[0,1]\times K)=\AP(H_+[0,1]\times K)\simeq C(K).
\]
\end{exer}

\section*{Notes to Chapter~\thechapter}

E.~Glasner and B.~Weiss \cite{GW2} studied local equicontinuity
for cascades. In our joint work with E.~Glasner \cite{GM-NewAlg08}
we introduced strongly uniformly continuous functions and the
corresponding class of dynamical systems. One motivation was to
understand the position of $LE(G)$ between $\Asp(G)$ and $\UC(G)$.

V.V.~Uspenskij's description of the Roelcke compactification of
$H_+[0,1]$ by curves in the square \cite{U01,Usp-comp} is essential
in the geometric proof of Theorem~\ref{interval}. He also obtained
the triviality of all adjoint continuous representations of this
group (unpublished, see \cite[Remark~6.10(6)]{GM-NewAlg08}).
Using Uspenskij's results on the universality and topological
simplicity of $\Is(\U_1)$ \cite{Usp-sub}, V.G.~Pestov
\cite[Corollary~1.4]{Pe-new} deduced the reflexive triviality of
$\Is(\U_1)$ from that of $H_+[0,1]$. The same idea applies to
SUC-triviality (Lemma~\ref{l:observation}).

T.~Ibarluc\'ia
\cite[Theorem~2.9]{Ibar} used continuous model theory to prove that
every Roelcke precompact Polish group $G$ satisfies $\WAP(G)=\Asp(G)=\SUC(G)$.

In \cite[Question~9.14]{GM-NewAlg08} we asked whether
${\adj}(G)=\SUC(G)$, even for $G=\R$, and how ${\adj}(G)$ is related
to $LE(G)$. Theorems~\ref{q:adj=suc} and~\ref{t:adj-proper-SUC}
answer these questions. The distinction between individual
matrix coefficients and the closed algebra they generate is
essential. In Example~\ref{e:adj-product} even the product of two
such coefficients need not be a coefficient of this kind.

L.~Nguyen Van Th\'e pointed out an error in the proof of
\cite[Theorem~13.8]{GM-NewAlg08}. The revised version of that
paper contains an additional section on topological
$2$-transitivity. See also Section~\ref{s:two-transitivity}.

I used continuous biadditive mappings to construct minimal topological
groups already in~\cite{Me-min95}.
In the proof of V.G.~Pestov's conjecture on minimal groups
\cite{Me-allmin08}, the role of $\UC(G)$ is to provide enough
matrix coefficients to recover the topology of $G$. The same
retraction in Theorem~\ref{t:minimal-retract} realizes $G$ both as
a quotient and as a closed subgroup of a minimal group, giving
the two conclusions sought by A.V.~Arhangel'skii.

\chapter{Rosenthal Banach spaces and tame dynamical systems}
\label{s:Rostame}

A. K\"ohler \cite[pp.~179, 186]{Ko} introduced the notion of tameness
for systems generated by a single continuous selfmap under the name
\emph{regularity}. E. Glasner \cite[pp.~284, 286]{Gl-tame} introduced
the term \emph{tame}.
Tameness arises in symbolic codings and substitutions
\cite[\S\S4--6, arXiv version]{GM-MoreTame18}, in the study of
aperiodic tilings (see J.-B. Aujogue,
\href{https://msp.org/agt/2015/15-4/agt-v15-n4-p09-p.pdf}{\emph{Algebr. Geom. Topol.}
\textbf{15} (2015), Theorem~7.1, p.~2230}, on almost canonical model sets)
and in model theory \cite[Proposition~3.5]{Ibar}.

Classical Sturmian systems are tame but not HNS
(Example~\ref{e:tameNOThns}(2) and Remark~\ref{r:add}).
More generally, every circularly ordered compact $S$-system with
jointly continuous action is Rosenthal representable and hence tame
(Theorem~\ref{t:CoisWRN}).

The role of tame systems in the dynamical BFT dichotomy
(Theorem~\ref{D-BFT}) is analogous to that of Banach spaces containing
no isomorphic copy of $\ell_1$ (\emph{Rosenthal Banach spaces}) in
Rosenthal's dichotomy. The connection is seen in the eventual
fragmentability of orbit families and in the representations of the
corresponding cyclic compactifications. In particular, a compact
metrizable $S$-system with jointly continuous action is tame iff it is
representable on a separable Rosenthal Banach space (Theorem~\ref{tame-eq}).

\section{Tame systems and semigroups}
\label{s:tame}

Throughout this section $S$ is a semitopological semigroup. Its actions
are separately continuous and are unital when $S$ is a monoid.
We specify joint continuity when needed. For the first theorem see
\cite[Proposition~5.6]{GM-rose12} for groups and
\cite[Theorem~4.8]{GM-Event-tame16} for monoids.

\begin{thm} \label{t:tame-f}
Let $X$ be a compact $S$-space and $f\in C(X)$.
	The following conditions are equivalent:
	\ben
	\item
	$f \in \Tame_{s.c}(X)$. %
	\item
	$fS$ is a tame family.
	\item
	${\cls}_p(fS) \subset {\mathcal F}(X)$.
	\item $fS$ is an eventually fragmented family.
	\item For every countably infinite $A\subseteq S$ there exists an
	infinite $A'\subseteq A$ such that $(X,\rho_{f,A'})$ is separable,
	where
	\[
	 \rho_{f,A'}(x,y):=\sup_{s\in A'}|f(sx)-f(sy)|.
	\]
\item The cyclic $S$-space $X_f$ is weakly Rosenthal representable.
	\een
\end{thm}
\begin{proof}
Conditions (1)--(4) are equivalent by Definition~\ref{d:TameFunct}
and Theorem~\ref{f:sub-fr}. For countably infinite $A'\subseteq S$,
Theorem~\ref{t:countDetermined} gives that $fA'$ is fragmented iff
$(X,\rho_{f,A'})$ is separable. Indeed, the pseudometric for any
subfamily of $fA'$ is dominated by $\rho_{f,A'}$. Now enumerate $A$
without repetitions to obtain (5) from (4). Conversely, a sequence
in $fS$ has a constant subsequence or a subsequence of distinct
translates. In the latter case apply (5) to the corresponding elements
of $S$.

For (2) $\Rightarrow$ (6) consider the cyclic compactification
$\pi_f\colon X\to X_f$ of Lemma~\ref{l:classes}(1). It is onto by
compactness, and $(\widehat e\,t)\circ\pi_f=ft$ for each $t\in S^1$.
Adjoining $f$ to $fS$ preserves tameness. Hence the bounded
$S$-invariant family $\widehat e S^1$ is tame, since its pullback
$fS^1$ is tame. It separates the points of $X_f$, so
Theorem~\ref{t:WRN}(1) applies. Conversely, (6) implies that $X_f$
is tame by Theorem~\ref{t:Bomba}(1). Since $f=\widehat e\circ\pi_f$,
we obtain (1) by Definition~\ref{d:AspTameComes}.
\end{proof}

Thus even for nonmetrizable $X$ every tame function comes from a
weakly Rosenthal representable cyclic factor. Under the equivalent
conditions above, the representation in (6) can be chosen strongly
continuous iff $f\in\RUC(X)$. Indeed, in this case the action on $X_f$
is jointly continuous by Lemma~\ref{l:classes}(1), so
Theorem~\ref{t:WRN} applies. Conversely, a proper strongly continuous
representation induces a jointly continuous action on the compact
image of $X_f$, whence $f\in\RUC(X)$. In particular, for a jointly
continuous action on $X$ one can use $\Tame(X)$ in (1) and a strongly
continuous representation in (6).

\begin{thm}  \label{t:EnvTame}
	Let $X$ be a separately continuous compact $S$-system. Then $X$ is tame if and only if the translation $\lambda_p \colon X \to X,
	\ x \mapsto p x$ is a fragmented map for every element $p \in E(X)$ of the enveloping semigroup.
\end{thm}
\begin{proof}
For every $f\in C(X)$ the map $p\mapsto f\circ p$ from $E=E(X)$
to $\R^X$ is continuous for the pointwise topologies. By compactness
of $E$ and density of $j(S)$ we have
\[
 {\cls}_p(fS)=fE=\{f\circ p:p\in E\}.
\]
Thus by Definitions~\ref{d:TameFunct} and~\ref{d:HNS+tame}, $X$ is
tame iff $f\circ p$ is fragmented for every $f\in C(X)$ and $p\in E$.
By Lemma~\ref{r:fr1}(3) this is equivalent to $E\subseteq\F(X,X)$.
\end{proof}

Recall the inclusions in Section~\ref{s:FUNCTIONS}. We give a proof
using the enveloping semigroup (cf.~\cite[Lemma~6.15, arXiv version]{GM-AffComp13}).

\begin{lem} \label{l:ourclasses}
Every WAP system is HNS and every HNS system is tame. Hence for
every $S$-space $X$ (in particular for $X=S$) we have
\[
 \WAP(X)\subseteq\Asp_{s.c}(X)\subseteq\Tame_{s.c}(X),\qquad
 \WAP(X)\cap\RUC(X)\subseteq\Asp(X)\subseteq\Tame(X).
\]
\end{lem}
\begin{proof}
Let $X$ be compact. If $(S,X)$ is WAP, every $p\in E(X)$ is
continuous, so the evaluation map $E(X)\times X\to X$ is separately
continuous. By Lemma~\ref{l:FrFa}(1), $E(X)$ is a fragmented family.
In particular the translations form a fragmented family, so $X$ is HNS.

For any HNS system the family of translations is fragmented and so
is its pointwise closure $E(X)$ by Lemma~\ref{l:fr-f-cls}. In
particular each member of $E(X)$ is fragmented. Thus $X$ is tame
by Theorem~\ref{t:EnvTame}. For arbitrary $X$ the two chains follow
by taking separately and jointly continuous compactifications,
respectively (Remark~\ref{r:sc-joint-classes}(1)).
\end{proof}

Another proof of Lemma~\ref{l:ourclasses} follows from
Theorem~\ref{t:Bomba}, since every reflexive Banach space is Asplund
and every Asplund space is Rosenthal.

For compact metrizable $X$, tameness is equivalent to \emph{eventual
fragmentability} of the family of translations. That is, every countably
infinite $C\subseteq S$ contains an infinite $K$ such that
$\{x\mapsto sx:s\in K\}$ is fragmented. See
\cite[Theorem~4.9(1),(8)]{GM-Event-tame16} for monoids. Adjoining an
isolated identity does not affect either condition.

\begin{lem} \label{l:both} \emph{(cf.~\cite[Lemma~6.16, arXiv version]{GM-AffComp13})}
	\ben
	\item
	For every $S$
	the class of tame $S$-systems is closed under closed subsystems,
	arbitrary products and factors.
	\item
	For every tame compact $S$-system $X$
	the corresponding enveloping semigroup $E(X)$ is
	tame both as an $S$-system and as a semigroup.
	\item
	Let $P$ be a tame semigroup (Definition~\ref{d:sem2}) and
	$\nu\colon S\to P$ a continuous homomorphism with
	$\nu(S)\subseteq\Lambda(P)$. If $S$ has an identity $e$, assume
	that $\nu(e)x=x$ for all $x\in P$. Then $P$ is tame for the
	action $sx=\nu(s)x$.
	\item Up to isomorphism, the tame semigroups are precisely the
	enveloping semigroups of compact tame systems.
	\een
\end{lem}
\begin{proof}
(1) We use Theorem~\ref{t:EnvTame} as in
\cite[Lemma~5.4]{GM-rose12}. For a closed subsystem apply
Lemma~\ref{l:Env-all}(3) and restrict the fragmented maps.
For a factor $q\colon X\to Y$, each $p_Y\in E(Y)$ lifts to
$p_X\in E(X)$ with $p_Yq=qp_X$ by Lemma~\ref{l:Env-all}(2).
Since $qp_X$ is fragmented, so is $p_Y$ by Lemma~\ref{r:fr1}(1).
For a product, each $p$ in its enveloping semigroup acts coordinatewise
by elements of the enveloping semigroups of the factors. Apply
Lemma~\ref{r:fr1}(2) to the coordinate projections.

(2) Put $E=E(S,X)$. Under $sp=j(s)p$, $E$ is a closed
$S$-subsystem of the product $X^X$, hence tame by (1).
By right topologicity the map $p\mapsto\lambda_p$ from $E$ to $E^E$
is continuous. Thus
\[
 E(S,E)={\cls}_p\{\lambda_{j(s)}:s\in S\}
       =\{\lambda_p:p\in E\}.
\]
By Theorem~\ref{t:EnvTame} each $\lambda_p$ is fragmented on $E$.

(3) The action is separately continuous by right topologicity and
$\nu(S)\subseteq\Lambda(P)$. Put $Q=\overline{\nu(S)}\subseteq P$.
As in (2), continuity of $a\mapsto\lambda_a$ from $P$ to $P^P$ gives
\[
 E(S,P)=\{\lambda_a\colon P\to P:a\in Q\}.
\]
All these maps are fragmented by hypothesis. Apply
Theorem~\ref{t:EnvTame}.

(4) One direction follows from (2). Conversely, let $P$ be a
tame semigroup and take $S=\Lambda(P)$. By Remark~\ref{r:env=crtadm},
$P\cong E(S,P^1)$ via $p\mapsto\lambda_p$. Each $\lambda_p$ is
fragmented on $P^1$, since it is fragmented on $P$ and the identity,
if adjoined, is isolated. Hence $(S,P^1)$ is tame by
Theorem~\ref{t:EnvTame}.
\end{proof}

\begin{thm} \label{t:tame2} \cite[Theorem~6.18, arXiv version]{GM-AffComp13}
Let $V$ be a Banach space, $\Theta=\Theta(V)$ and $\E=\E(V)$.
Consider the action of $\Theta^{op}$ with the weak operator topology
on the weak-star compact unit ball $B^*=B_{V^*}$ given by
$T^{op}\psi=T^*\psi$. The following conditions are equivalent.
	\ben
	\item
	$V$ is a Rosenthal Banach space.
	\item $(\Theta^{op},B^*)$ is a tame system.
	\item $p \colon B ^* \to B^*$ is a fragmented map for each $p \in \E$. %
	\item
	$\E$ is a tame %
	semigroup.

	\een
\end{thm}
\begin{proof}
The assertions are immediate for $V=\{0\}$. Suppose $V\ne\{0\}$.
Since $\E=E(\Theta^{op},B^*)$, Theorem~\ref{t:EnvTame} gives
(2) $\Leftrightarrow$ (3), and Lemma~\ref{l:both}(2) gives
(2) $\Rightarrow$ (4).

(4) $\Rightarrow$ (2). By Lemma~\ref{l:transit}(5),
$\Lambda(\E)=\Theta^{op}$. Hence $(\Theta^{op},\E)$ is tame by
Lemma~\ref{l:both}(3). For $\psi\in S_{V^*}$ the continuous
$\Theta^{op}$-map $q_\psi\colon\E\to B^*$, $p\mapsto p\psi$, is
onto by Lemma~\ref{l:transit}(4). Apply Lemma~\ref{l:both}(1).

(3) $\Rightarrow$ (1). Fix $v\in S_V$. By Lemma~\ref{l:transit}(2),
$v\E=B^{**}$. Thus each $\phi\in B^{**}$ restricts to a fragmented
function $\phi=v\circ p\colon B^*\to\R$ for some $p\in\E$, since
$v$ is weak-star continuous on $B^*$. Now apply
Theorem~\ref{f:RosFr}(2) (see also \cite[Proposition~4.12]{GM-rose12}).

(1) $\Rightarrow$ (3). By Lemma~\ref{l:W=E}(2) we may regard
$p\in\E$ as a linear contraction on $V^*$. For every $v\in V$ we have
$v\circ p\in V^{**}$, so its restriction to $B^*$ is fragmented by
Theorem~\ref{f:RosFr}(2). Since $V$ separates points of $B^*$,
Lemma~\ref{r:fr1}(2) gives $p\in\F(B^*,B^*)$.
\end{proof}

\sk
\subsection{A dynamical version of the Bourgain-Fremlin-Talagrand dichotomy}\label{s:dynamical-BFT}

Recall that a compact space $K$ is a \emph{Rosenthal compactum}%
\index{Rosenthal compactum}\index{compact space!Rosenthal}
\cite[p.~293]{Godefroy} if it is homeomorphic to a pointwise compact
subset of the space $\calB_1(X)$ of real valued functions of the first
Baire class on a Polish space $X$. Every compact metrizable space is
Rosenthal. The classical \emph{Helly compactum}\index{Helly compactum}
$M_+(I,I)$ of all nondecreasing selfmaps of $I=[0,1]$ in the pointwise
topology is a separable first countable nonmetrizable Rosenthal
compactum which is not hereditarily separable. Another Rosenthal
compactum is the \emph{two arrows} (or \emph{split interval}) space%
\index{topological space!two arrows}\index{topological space!split interval}
of Alexandroff and Urysohn (see \cite{Eng}).

A topological space $K$ is \emph{Fr\'echet} (or \emph{Fr\'echet--Urysohn})%
\index{topological space!Fr\'echet}
if for every $A\subset K$ and every
$x\in {\cls}(A)$ there exists a
sequence of elements of $A$ which converges to $x$.
H.P.~Rosenthal~\cite{Ros1} proved that every pointwise compact family
of Baire class one functions on a Polish space is sequentially compact.
By the angelicity theorem of Bourgain, Fremlin and Talagrand
\cite[Theorem~3F]{BFT}, every Rosenthal compactum is Fr\'echet.
The Stone--{\accent20 C}ech compactification $\beta\N$ cannot be embedded
in a Fr\'echet space, since every convergent sequence in $\beta\N$
is eventually constant.

\begin{remark} \label{r:BernNotTame}
Even for a metrizable cascade the enveloping semigroup need not be
Fr\'echet. For the Bernoulli shift $X=\{0,1\}^{\Z}$ we have
$E(\Z,X)\cong\beta\Z$ by Proposition~\ref{p:envBern}. To see directly
that the shift is not tame, take $f(x)=x(0)$. Its translates
$(fn)(x)=x(n)$ form an independent family (cf.~Example~\ref{ex:tame}(4)).
Apply Theorem~\ref{t:tame-f}.
\end{remark}

\begin{thm} \label{t:FrechetE}
Let $X$ be a compact $S$-system. If every $p\in E(X)$ is a pointwise
limit of a sequence of translations, then $(S,X)$ is tame and $E(X)$
is a tame semigroup. In particular, this holds if $E(X)$ is
Fr\'echet (e.g., Rosenthal) \cite[Theorem~6.19, arXiv version]{GM-AffComp13}.
\end{thm}
\begin{proof}
For $p\in E(X)$ choose a sequence $(s_n)$ in $S$ such that
$j(s_n)\to p$ in $E(X)$. For every $f\in C(X)$ the sequence
$(fs_n)$ converges pointwise to $f\circ p$. By Lemma~\ref{l:FrFa}(3)
the limit is fragmented. Hence $p$ is fragmented by Lemma~\ref{r:fr1}(3).
Now apply Theorem~\ref{t:EnvTame} and Lemma~\ref{l:both}(2).
\end{proof}

\begin{cor} \label{c:FrechetSisTame}
\emph{(cf.~\cite[Corollary~6.20, arXiv version]{GM-AffComp13})}
Every compact admissible right topological semigroup which is
Fr\'echet (e.g., Rosenthal) as a topological space is tame.
\end{cor}
\begin{proof}
Let $P$ be such a semigroup. By Remark~\ref{r:env=crtadm},
$E(\Lambda(P),P^1)\cong P$.
	Hence the system $(\Lambda(P),P^1)$ is tame by Theorem~\ref{t:FrechetE}.
	By Theorem~\ref{t:EnvTame} each left translation by $p\in P$ on $P^1$
	is fragmented, and so is its restriction to $P$.
\end{proof}

For the following formulation of the BFT dichotomy see
\cite[Theorem~3.1]{GM-hns06} and \cite[Fact~4.1]{GM-rose12}.
See also Todor{\accent20 c}evi\'c \cite[\S13]{To-b}.
\begin{thm} \label{f:BFTusual} \
	\begin{enumerate}
		\item Every Rosenthal compactum is Fr\'echet \cite[Theorem~3F]{BFT}.
		\item (Bourgain-Fremlin-Talagrand  (BFT) dichotomy)\index{BFT dichotomy}
		Let $X$ be a Polish space and let $\{f_n\}_{n\in \N} \subset
		C(X)$ be a sequence of real valued functions which is {\em
			pointwise bounded}.
		Let $K$ be the pointwise closure of $\{f_n\}_{n\in \N}$
		in $\R^X$. Then either $K\subseteq\calB_1(X)$ (so $K$ is a
		Rosenthal compactum) or $K$ contains a homeomorphic copy of $\beta\N$.
	\end{enumerate}
\end{thm}

For continuous group actions the dynamical dichotomy was proved in
\cite[Theorem~3.2]{GM-hns06}. For separately continuous monoid actions
see \cite[Fact~6.21, arXiv version]{GM-AffComp13}. We give a proof for
semitopological semigroups using fragmentability and independence
of translates.

\begin{thm} \label{D-BFT} (Dynamical BFT dichotomy)
Let $X$ be a compact metrizable $S$-system and let $E=E(X)$.
Exactly one of the following alternatives holds.
	\begin{enumerate}
		\item
		$E$ is a separable Rosenthal compactum, hence
		${\card} E\leq 2^{\aleph_0}$.
		\item
		$E$ contains a homeomorphic copy of $\beta\N$, hence
		${\card} E=2^{2^{\aleph_0}}$.
	\end{enumerate}
	The first possibility %
	holds iff $X$ is a tame $S$-system.
\end{thm}
\begin{proof}
By Lemma~\ref{l:Env-all}(5), $E$ is separable. Suppose first that
$X$ is tame. Choose a point-separating sequence $(f_n)_{n\geq1}$ in
the unit ball of $C(X)$. Let $Y$ be the one-point compactification of
the topological sum of copies $X_n$ of $X$, $n\geq1$. For $p\in E$ put
\[
u_p(x,n)=2^{-n}f_n(px),\qquad u_p(\infty)=0.
\]
Then $Y$ is compact metrizable and $p\mapsto u_p$ is a pointwise
embedding of $E$ onto the pointwise closure of the bounded family
$\{u_{j(s)}:s\in S\}\subset C(Y)$. Each $u_p|_{X_n}$ is Baire~1 by
Theorem~\ref{t:tame-f} and Lemma~\ref{Baire-1}(2). Taking the $m$-th
continuous approximant on the first $m$ copies and zero elsewhere
gives $u_p\in\calB_1(Y)$. Hence $E$ is Rosenthal and thus
Fr\'echet by Theorem~\ref{f:BFTusual}(1). Every point of $E$
is a limit of a sequence from a fixed countable dense subset, so
$\card E\leq 2^{\aleph_0}$.

Suppose now that $X$ is not tame. By Theorem~\ref{t:tame-f} there
are $f\in C(X)$ and $s_n\in S$ such that $(fs_n)$ is independent,
say with thresholds $a<b$ (Definition~\ref{d:ind}). Extend
$n\mapsto j(s_n)$ to a continuous map
$r\colon\beta\N\to E$. We show that $r$ is injective
(cf.~\cite[Proposition~5.2]{Ko}).

Given distinct ultrafilters $u,v\in\beta\N$, choose $A\subseteq\N$
with $A\in u$ and $\N\setminus A\in v$. By independence the closed
conditions
\[
 f(s_nx)\leq a\quad(n\in A),\qquad
 f(s_nx)\geq b\quad(n\notin A)
\]
have the finite intersection property. Compactness gives $x\in X$
satisfying all of them. Taking the corresponding ultrafilter limits
we get
\[
 f(r(u)x)\leq a<b\leq f(r(v)x).
\]
Thus $r$ embeds $\beta\N$ into $E$. Since $E$ is a continuous image
of $\beta\N$ as well (extend an enumeration of a countable dense
subset), its cardinality is $2^{2^{\aleph_0}}$.
\end{proof}

The second part of the proof shows that $E(X)$ contains a copy of
$\beta\N$ for \emph{every} compact nontame system $X$. The converse
can fail without metrizability. Indeed, the compact group
$G=\{0,1\}^{\mathcal P(\N)}$ acting on itself by translations is
equicontinuous, and $E(G,G)\cong G$ contains $\beta\N$ via
$u\mapsto(\mathbf{1}_u(A))_{A\subseteq\N}$.

\sk

\begin{thm} \label{tame-eq}
The following conditions on a compact metrizable $S$-system $X$
are equivalent.
	\begin{enumerate}
		\item
		$(S,X)$ is tame.

		\item
		$\card(E(X))\leq 2^{\aleph_0}$.

		\item
		$E(X)$ is Fr\'echet--Urysohn.

		\item
		Every element of $E(X)$ is of Baire class 1.

		\item $(S,X)$ is weakly representable on a separable Rosenthal Banach space.

	\end{enumerate}
If the action on $X$ is jointly continuous, the representation in (5)
can be chosen strongly continuous.
\end{thm}
\begin{proof}
Theorem~\ref{D-BFT} gives (1) $\Leftrightarrow$ (2) and, together
with Theorem~\ref{f:BFTusual}(1), (1) $\Rightarrow$ (3).
The converse is Theorem~\ref{t:FrechetE}. For (1) $\Leftrightarrow$ (4)
use Theorem~\ref{t:EnvTame} and Lemma~\ref{Baire-1}(2).
Finally apply Theorem~\ref{t:Bomba}(2) for (1) $\Leftrightarrow$ (5)
and the assertion about joint continuity. For continuous group actions
see \cite[Theorem~6.3]{GMU08} and \cite[Theorem~6.9]{GM-rose12}.
For monoids see \cite[Theorem~7.1, arXiv version]{GM-AffComp13} and
\cite[Remark~3.7 and Theorem~4.9]{GM-Event-tame16}.
\end{proof}

Applying the dynamical dichotomy to the dual action on $B^*$ gives
the following result \cite[Theorem~6.22, arXiv version]{GM-AffComp13}.

\begin{thm} [BFT dichotomy for separable Banach spaces]\index{BFT dichotomy for Banach spaces} \label{t:W=Ros-c}
	Let $V$ be a separable Banach space and let $\E=\E(V)$ be its
	(separable) enveloping semigroup. Exactly one of the following
	alternatives holds.
	\begin{enumerate}
		\item
		$\E$ is a Rosenthal compactum, hence ${\card}\E\leq 2^{\aleph_0}$.
		\item
		$\E$ contains a homeomorphic copy of $\beta\N$, hence
		${\card}\E=2^{2^{\aleph_0}}$.
	\end{enumerate}
	The first possibility holds iff $V$ is a Rosenthal Banach space.
\end{thm}
\begin{proof}
Since $V$ is separable, $B^*$ is weak-star metrizable.
By Theorem~\ref{t:tame2}, $V$ is Rosenthal iff $(\Theta^{op},B^*)$
is tame. Apply Theorem~\ref{D-BFT} to this separately continuous
action, recalling that $\E=E(\Theta^{op},B^*)$.
\end{proof}

\sk
We return to the independence argument in Theorem~\ref{D-BFT}.
A sequence $\{(A_{n,0},A_{n,1})\}_{n\in\N}$ of pairs of subsets of $X$
with $A_{n,0}\cap A_{n,1}=\emptyset$ for each $n$ is
\emph{independent}\index{independent sequence} if for every nonempty
finite $F\subseteq\N$ and $\sig\colon F\to\{0,1\}$ we have
$\bigcap_{n\in F} A_{n,\sig(n)}\ne\emptyset$.
It is said to be {\em convergent} if for every $x\in X$, either
$x \not\in A_{n,0}$ for all but finitely many $n$,
or $x \not\in A_{n,1}$ for all but finitely many $n$.

For example, if $\{f_n\}_{n\in \N}$ is a pointwise convergent sequence %
of continuous functions then for every two real numbers $s < t$
the sequence
$\{(f_n^{-1}(-\infty,s],f_n^{-1}[t,\infty))\}_{n\in \N}$ is
convergent. For $X=\{0,1\}^\N$ the pairs given by
$A_{n,i}=\{x\in X:x(n)=i\}$ form an independent sequence.
On the subset of finitely supported sequences these pairs are
both independent and convergent.

The following assertion is the combinatorial essence of Rosenthal's
theorem \cite{Ros74} (see also \cite[\S8.2]{GM-survey14}).
\emph{Every sequence of disjoint pairs of subsets of a set $X$ has
a convergent subsequence or an independent subsequence.}

\begin{proof}
Consider the countable collection of all finite intersections $C$
of the sets $A_{n,i}$, including $X$ as the empty intersection.
For each $C$ in turn pass to a subsequence converging on $C$ whenever
possible. A diagonal subsequence then has the following property
for each $C$. Either it converges on $C$ or no subsequence converges
on $C$, since deleting finitely many terms does not affect convergence.
Write $M\subseteq\N$ for its index set.

Assume that convergence fails on $X$. Whenever convergence fails on
$C$, it also fails on both $C\cap A_{n,0}$ and $C\cap A_{n,1}$ for
all but finitely many $n\in M$. Indeed, otherwise for some $i$ there is
an infinite $L\subseteq M$ such that we have convergence on
$C\cap A_{n,i}$ for every $n\in L$. Each $x\in C$ either belongs to
one of these intersections or avoids $A_{n,i}$ for every $n\in L$.
Thus the subsequence indexed by $L$ converges on $C$, a contradiction.

Starting with $X$, choose successively increasing indices in $M$ so
that convergence still fails on every intersection obtained by choosing
one set from each selected pair. At each step there are only finitely
many intersections to consider. They are all nonempty, proving
independence.
\end{proof}

\sk
\section{\texorpdfstring{Todor{\accent20 c}evi\'c's}{Todorcevic's} trichotomy and topological obstructions for being \texorpdfstring{$E(X)$}{E(X)}} \label{s:tri}

Which compact spaces $K$ can occur as $E(X)$ for a compact metrizable
$S$-system $X$?\openquestionintext{q:ellis-compacta}{\S\ref*{s:tri}}{compacta occurring as $E(X)$ for compact metrizable systems} Necessarily $K$ is separable, since the translations
form a separable subspace of $C(X,X)$ in the uniform topology.
Theorem~\ref{D-BFT} excludes every non-Fr\'echet compactum of
cardinality $\mathbf c=2^{\aleph_0}$, even if it is separable.

For example, extend the family of branches of the countable binary
tree, identified with $\N$, to a maximal almost disjoint family
$\mathcal A$ of infinite subsets of $\N$. Then $|\mathcal A|=\mathbf c$.
In $\N\cup\mathcal A$ the integers are isolated and the basic
neighborhoods of $A\in\mathcal A$ are $\{A\}\cup(A\setminus F)$,
$F\subset\N$ finite. In the one-point compactification of this locally
compact space, $\N$ is dense but no sequence in $\N$ converges to
$\infty$. Indeed, every infinite range meets some $A$ in an infinite
set, and $\{A\}\cup A$ is compact.

\sk

We introduce two subclasses of tame metric dynamical systems.

\begin{defin} \label{d:Tame_k} \cite[Definition~0.2]{GM-TC}
Let $(T,X)$ be a compact metrizable dynamical system
	and $E(T,X)$ be its (necessarily separable) enveloping semigroup.
We call the system
	\ben
	\item[(1)] tame$_\mathbf{1}$ if $E(T,X)$ is first countable; %
	\item[(2)] tame$_\mathbf{2}$ if $E(T,X)$ is hereditarily separable. %
	\een
	The corresponding classes will be denoted by
	$\mathrm{Tame}_\mathbf{1}$ and $\mathrm{Tame}_\mathbf{2}$ respectively.
	As is shown in Proposition \ref{r:incl} below, we have
	$$
\mathrm{Tame}_\mathbf{2} \subsetneq \mathrm{Tame}_\mathbf{1} \subsetneq \mathrm{Tame}.
	$$
\end{defin}

The hierarchy reflects the results of Todor{\accent20 c}evi\'c and of
Argyros, Dodos and Kanellopoulos on separable Rosenthal compacta.

\begin{thm} \label{tri} \index{Todorcevic's trichotomy@Todor{\accent20 c}evi\'c's trichotomy}
(Todor{\accent20 c}evi\'c's trichotomy
\cite{To}, \cite[Theorem~3 and \S\S4.3.5--4.3.7, arXiv version]{A-D-K})
	Let $K$ be a non-metrizable separable Rosenthal compactum.
Then exactly one of the following alternatives holds.
	\begin{enumerate}
		\item[(0)]
		$K$ is not first countable
		(it then contains a copy of
		$A({\bf c})$, the
		Alexandroff compactification of a discrete space of size continuum).
		\item[(1)]
		$K$ is first countable but $K$ is not hereditarily separable
		(it then  contains
		either a copy of
		$D(\{0,1\}^\N)$, the \textit{Alexandroff duplicate of
			the Cantor set}, or $\widehat{D}(S(\{0,1\}^\N))$, the \textit{extended duplicate of the split Cantor set}).
		\item[(2)]
		$K$ is hereditarily separable and non-metrizable
		(it then contains a copy of the split interval).
	\end{enumerate}
\end{thm}

In (0) and (1) we have used that the extended compacta
$\widehat A(2^\N)$ and $\widehat D(2^\N)$ of \cite{A-D-K}
contain copies of $A({\bf c})$ and $D(2^\N)$, respectively.

\br

We will also use the following theorem of R.~Pol
\cite[Section~4, Theorem~3.3]{Pol}
(see also \cite{Debs} and \cite[Theorem~0.4]{GM-TC}).

\begin{thm}\label{Pol}
	For a separable Rosenthal compactum $K$ the following conditions are equivalent:
	\begin{enumerate}
		\item
		$K$ is perfectly normal.
		\item
		$K$ is hereditarily separable.
		\item
		$K$ contains no discrete subspace of cardinality continuum.
	\end{enumerate}
\end{thm}

Thus every hereditarily separable Rosenthal compactum is first
countable, since in a compact space every $G_\delta$ point has a
countable local base. On the other hand, collapsing the nonisolated
layer of $D(\{0,1\}^\N)$ to a point gives $A({\bf c})$.
Thus a first countable Rosenthal compactum can have a quotient
which is not first countable (see \cite{To,Debs}).
Similarly, a tame$_\mathbf{1}$ system can have a factor or a subsystem
which is not tame$_\mathbf{1}$ (Remark~\ref{r:tri}). The class
$\mathrm{Tame}_\mathbf{1}$ is closed under countable products of
$S$-systems, since the enveloping semigroup of the product embeds in
the product of the enveloping semigroups. The class
$\mathrm{Tame}_\mathbf{2}$ is closed under subsystems and factors by
Lemma~\ref{l:Env-all}(2),(3), since hereditary separability passes
to continuous images.

Even the product of two tame$_\mathbf{2}$ systems need not be
tame$_\mathbf{2}$ \cite[Proposition~4.1(2)]{GM-TC}. Take two
Sturmian cascades with $1,\alpha,\beta$ rationally independent.
By density of $\{(n\alpha,n\beta):n\in\Z\}$ in $\T^2$ we can
approach any pair of angles independently from either side. Hence the
enveloping semigroup of the product contains the square of Ellis'
double circle (Remark~\ref{r:add}). In this square the points
$(t^+,t^-)$, $t\in\T$, form an uncountable discrete subspace.

\sk

\begin{prop} \label{r:incl}
For compact metrizable $S$-systems we have
	$$
\mathrm{RN}\subseteq\mathrm{HNS} \subsetneq \mathrm{Tame}_\mathbf{2}
\subsetneq \mathrm{Tame}_\mathbf{1} \subsetneq \Tame.
$$
For jointly continuous actions $\mathrm{RN}=\mathrm{HNS}$.
\end{prop}
\begin{proof}
By Theorems~\ref{t:Bomba}(2) and~\ref{t:GMUnew}, HNS is equivalent
both to weak Asplund representability and to metrizability of $E(X)$.
This gives the first two inclusions and the equality for jointly
continuous actions. For separately continuous actions the first
inclusion can be strict. The HNS action on two convergent sequences
on p.~\pageref{ex:Asp-sc-group} is not jointly continuous, whereas
a strong representation induces a jointly continuous action.

If $E(X)$ is hereditarily separable, it cannot contain $\beta\N$.
Indeed, choosing for each $A\in\mathcal A$ as above a free
ultrafilter containing $A$ gives an uncountable discrete subspace
of $\beta\N$. By Theorem~\ref{D-BFT}, $E(X)$ is Rosenthal and hence
first countable by Theorem~\ref{Pol}. First countability implies
the Fr\'echet property, so Theorem~\ref{t:FrechetE} gives tameness.
For the three strict inclusions see, respectively,
Corollary~\ref{cor:St}, Example~\ref{ex:Helly} and
Proposition~\ref{ex:T}.
\end{proof}

\begin{remark} \label{r:tri}
There are tame metric dynamical systems of all three types
(see also \cite[Examples~5.7--5.9]{GM-TC}).
\end{remark}
\begin{enumerate}
		\item
Let $n\geq2$. In \cite{Ellis-93} Ellis, following Furstenberg's
	classical work \cite{Furst-63-Poisson}, investigates the projective
	action of $\GL(n,\R)$
	on the projective space $\mathbb{P}^{n-1}$. It follows from his
	results that the corresponding enveloping semigroup is
	not first countable.
	In a later work \cite{Ak-98}, Akin studies the action of $G=\GL(n,\R)$
on the sphere $\mathbb{S}^{n-1}$, $g\cdot x=gx/\|gx\|$, and shows
that its enveloping semigroup is first countable but nonmetrizable.
Put $D_1=(G,\mathbb{P}^{n-1})$ and $D_2=(G,\mathbb{S}^{n-1})$.
The quotient map onto projective space induces a continuous surjection
$E(D_2)\to E(D_1)$. Being closed, this map preserves the Fr\'echet
property. Thus both systems are tame and neither is HNS.
Moreover, $E(D_2)$ cannot be hereditarily separable, since otherwise
$E(D_1)$ would be so and hence first countable.
Thus {\bf the class Tame$_\mathbf{1}$ is not closed under factors}.

	\item
Let $d\geq2$, $G=\GL(d,\R)$, $X_1=\mathbb S^{d-1}$ and
$X_2=\mathbb P^{d-1}$. Take the disjoint sum $X=X_1\sqcup X_2$.
Restriction induces an isomorphism $E(G,X)\to E(G,X_1)$, since the
restriction of each $p$ to $X_2$ is determined by $p|_{X_1}$ via
the factor map $X_1\to X_2$. Thus the tame$_\mathbf{1}$ system
$(G,X)$ has a subsystem $(G,X_2)$ which is not tame$_\mathbf{1}$. Hence
	{\bf the class Tame$_\mathbf{1}$ is not closed under subsystems}.

\item The natural action of $\GL(n,\R)$ on the one-point
compactification $X_n=\R^n\cup\{\infty\}$ is tame by the proof of
Theorem~\ref{t:LinAreTame}. For $n\geq2$ it is not tame$_\mathbf{1}$
\cite[Theorem~7.1 and Lemma~7.3]{GM-TC}. Indeed, $p=\lim_{k\to\infty}kI$
fixes $0$ and sends every other point to $\infty$. Given a countable
$C\subset X_n$, choose a line $L$ through $0$ missing all nonzero
vectors in $C$. The maps which fix $L$ pointwise and dilate a fixed
complement by $k$ converge to a map agreeing with $p$ on $C$ and
fixing $L$. Now apply Proposition~\ref{countable}.
	\item
Every circularly ordered compact $S$-system is tame. Indeed, the
invariant point-separating family of functions of bounded variation
in the proof of Theorem~\ref{t:CoisWRN} gives a weak Rosenthal
representation by Theorem~\ref{t:WRN}(1), strong for jointly continuous
actions. The classical Sturmian cascade is tame$_\mathbf{2}$ and
not HNS (Corollary~\ref{cor:St}). The same holds for an irrational
rotation split over any nonempty countable invariant set
\cite[Corollary~8.3]{GM-TC}, \cite[Corollary~6.5]{GM-CircOrd18}.
Every linearly ordered compact metric system is tame$_\mathbf{1}$
by Theorem~\ref{t:LOT1}.
	\item
	By Proposition \ref{ex:T},
	the
	circularly ordered system $(\T,H_+(\T))$ is tame but not tame$_\mathbf{1}$, where $H_+(\T)$
	is
	the Polish topological group of all c-order preserving homeomorphisms of the circle $\T$. Note also that
	the
	``circular analog of Helly's space" $M_+(\T,\T)$
	(which is a separable Rosenthal compactum) is not first countable
(see Remark~\ref{r:c-Helly} and
\cite[Proposition~8.10 and Remark~8.11]{GM-TC}).
\end{enumerate}

Answering a question of Talagrand, %
R.~Pol \cite{Pol86}
gave an example of a separable
compact Rosenthal space $K$ which cannot be
embedded in $\calB_1(X)$ for any compact metrizable $X$.
Following \cite[Definition~6.13]{GM-rose12}, we call a compact space
$K$ \emph{strongly Rosenthal} if it embeds in $\calB_1(X)$ for some
compact metrizable $X$. We call $K$
\emph{admissible}
if there exists a metrizable compact space $X$ and a bounded subset $Z
\subset C(X)$ with $K$ homeomorphic to a subspace of ${\cls}_p(Z)$, such that the pointwise closure
${\cls}_p(Z)$ of $Z$ in $\R^X$ consists of Baire 1 functions.
Clearly every admissible compactum is strongly Rosenthal.

\begin{thm} \label{t:EisAdmis}
\emph{(cf.~\cite[Lemma~6.14 and Proposition~6.15]{GM-rose12} for groups)}
	Let $X$ be a compact metrizable $S$-system. Then $(S,X)$ is tame iff the compactum
	$K:=E(X)$ is Rosenthal iff $E(X)$ is admissible.
\end{thm}

\begin{proof}
The embedding $p\mapsto u_p$ in the proof of Theorem~\ref{D-BFT}
gives admissibility for tame $X$. Every admissible compactum is
Rosenthal, and Theorem~\ref{t:FrechetE} gives the remaining implication.
\end{proof}

Thus Pol's separable compactum cannot be $E(X)$ for any compact
metrizable system. Is every separable strongly Rosenthal compactum
admissible?\openquestionintext{q:admissible-rosenthal}{\S\ref*{s:tri}}{admissibility of separable strongly Rosenthal compacta} This is equivalent to \cite[Problem~8.3]{Mar-Pol}.
Indeed, one may take the Cantor set as domain by pulling back along
a continuous surjection onto the given nonempty compact metric space.
A compact family of Baire~1 functions with a dense subset of
continuous functions can be made uniformly bounded by composing
with $\arctan$. Conversely, ${\cls}_p(Z)$ in the definition of
admissibility is such a family. For Aleksandrov--Urysohn compacta
associated with Borel almost disjoint families the answer is
affirmative by \cite[Theorem~8.4]{Mar-Pol}.
A negative answer in general would give a further obstruction to
being $E(X)$.

There is a useful Banach space characterization
\cite[Theorems~6.3(2) and~6.16]{GM-rose12}.
\emph{A compact space $K$ is admissible iff it is homeomorphic to
a weak$^*$ closed bounded subset of the second dual of a separable
Rosenthal Banach space $V$.}

Indeed, apply Theorem~\ref{t:general}(1) to $Z$ as above with the
trivial action, using Theorem~\ref{f:sub-fr} and Lemma~\ref{Baire-1}(2).
In that construction $V$ is separable, $\nu(Z)\subset B_V$ and
$\operatorname{span}\a(X)$ is norm dense in $V^*$. Thus
$u\mapsto (u(\a(x)))_{x\in X}$ maps the weak$^*$ closure of
$\nu(Z)$ in $V^{**}$ homeomorphically onto ${\cls}_p(Z)$.
Conversely, after rescaling, use $Z=B_V$ on the compact metrizable
space $(B_{V^*},w^*)$. By Goldstine's theorem the pointwise closure
identifies with $B_{V^{**}}$, whose elements are fragmented on
$B_{V^*}$ by Theorem~\ref{f:RosFr}(2), hence Baire~1.

Marciszewski proved the embedding into a bidual ball for a special
class of compacta \cite[\S6.2]{Mar89}. For the extension to compact
subspaces of $\calB_1(2^\omega)$ with a dense set of continuous
functions see \cite[Theorem~8.2]{Mar-Pol}.

\begin{examples} \label{e:tameNOThns} \
	\ben
	\item
The two-point semigroup compactifications of $\Z$ and $\R$
(cf.~Exercise~\ref{e:2casc} for $\Z$) are metrizable with jointly continuous
translation actions. Thus the characteristic function $\xi_\N$ on $\Z$ and $\arctan$ on $\R$ are
Asplund by Proposition~\ref{p:metrAlg}, since they extend continuously
to these compactifications. Neither is WAP. Evaluating at $n-m$ gives
distinct iterated limits, $1$ and $0$ in the first case, $\pi/2$ and
$-\pi/2$ in the second.

\item (See \cite[Example~14.10]{GM-hns06}.) Consider an irrational rotation $(\T,R_\alpha)$. Choose
	$x_0 \in \T$ and split each point of the orbit $x_n=x_0 + n \alpha$
	into two points  $x_n^{\pm}$.
	This procedure
	results in a {\em Sturmian} almost automorphic dynamical system $(T,X)$ which is a minimal almost
	1-1 extension of $(\T,R_\alpha)$.
Its enveloping semigroup consists of the isolated powers of $T$ and
Ellis' double circle (Remark~\ref{r:add}). It is hereditarily
separable and nonmetrizable. Thus the system is tame$_\mathbf{2}$
and fails to be HNS (Corollary~\ref{cor:St}).

	\item
For irrational $\a$ put $D=[-1/4,1/4)\pmod 1$. Then
\[
\varphi_D(n)=\operatorname{sgn}\cos(2\pi n\a)=2\,\ch_D(n\a)-1
\]
is tame on $\Z$ by Theorem~\ref{t:multi}, since the orbit misses
the endpoints and this is a relabeling of a proper two-color coding.
Its subshift is minimal and infinite. Indeed, a nonzero period would
give a nontrivial rotation preserving the arc, by density of the orbit.
If $\varphi_D$ were Asplund, its subshift would be HNS, being a factor
of an HNS compactification via the orbit coding of the continuous
extension. Nonsensitivity at coordinate zero would give a nonempty
open set all of whose translates are constant at that coordinate.
Such a set is a singleton, which forces a minimal compact cascade to
be finite. Thus $\varphi_D$ is not Asplund.

	\een
\end{examples}

\sk

\begin{thm} \label{t:WRNE(X)}
Let $X$ be a compact $S$-system. If $E(S,X)$ is a WRN compactum,
then $(S,X)$ is tame.
\end{thm}
\begin{proof}
By a theorem of Todor{\accent20 c}evi\'c a WRN compactum cannot contain a copy of $\beta\N$
\cite[Theorem~10.1]{GM-Event-tame16}. Now use the observation
following Theorem~\ref{D-BFT}, which applies without metrizability
(cf.~\cite[Theorem~3.16]{GM-Event-tame16}).
\end{proof}

In \cite[Question~3.17]{GM-Event-tame16} we asked whether the
enveloping semigroup of every compact metrizable tame system is a
WRN compactum. The following theorem gives a negative answer.

\begin{thm} \label{t:nonWRN-E}\label{q:WRN-E} \AIproofmark[OpenAI Codex]
There is a tame binary subshift $(\Z,X)$ such that $E(X)$ is not
a WRN compactum.
\end{thm}
\begin{proof}
First we construct a tame family of continuous functions on a compact
metrizable space. We will code it into a subshift so that evaluation
at the coding points gives the required obstruction to WRN.
Put $Y=(\omega+1)^\omega$, where $\omega+1$ is the one-point
compactification of the discrete space $\omega=\{0,1,\ldots\}$.
For a finite string $s\in\omega^{<\omega}$ let $[s]\subset Y$ be
the cylinder of its extensions. For finite $B\subset\omega$ put
\[
 f_{s,B}(y)=\ch_{[s]}(y)\,\ch_B(y(|s|)).
\]
Enumerate these clopen characteristic functions as $(f_i)_{i\geq1}$.

Every sequence in this family has a pointwise convergent subsequence.
For bounded lengths pass to a fixed length and then either to
pairwise distinct prefixes or to a constant prefix. In the first case
the cylinders are disjoint. In the second use sequential compactness
of $\{0,1\}^\omega$ for the functions $\ch_B$, all extended by zero
at the extra point. For unbounded lengths pass to lengths tending to
infinity. The diameters of the cylinders tend to zero in a compatible
product metric. Choosing one point in each cylinder and passing to a
subsequence we may assume these points converge to $y_*$. The functions
are eventually zero at each $y\ne y_*$. Pass to a further subsequence
at $y_*$. Thus the family is tame by Theorem~\ref{f:sub-fr}.

We realize these functions at the times $P=\{2^i:i\geq1\}$. For
$y\in Y$ define $x_y\in\{0,1\}^{\Z}$ by
\[
 x_y(2^i)=f_i(y),\qquad x_y(k)=0\quad(k\notin P).
\]
Let $(Tx)(k)=x(k+1)$ and put
\[
 X=\overline{\{T^m x_y:m\in\Z,\ y\in Y\}}.
\]
For $r\ne0$ the set $P\cap(P+r)$ is finite, since
$2^i-2^j=2^j(2^{i-j}-1)$ for $i>j$. Thus two prescribed positions
of ones allow only finitely many translating integers $m$. Since
$y\mapsto x_y$ is continuous and $Y$ is compact, every point of $X$
with at least two ones is itself some $T^m x_y$.

Given pairwise distinct integers $m_j$, pass by diagonalization to a subsequence
on which for each $r\in\Z$ membership of $m_j+r$ in $P$ is eventually
constant. For at most one $r$ is it eventually true. In that case write
$m_j+r=2^{i_j}$ on a tail and pass to a subsequence on which $f_{i_j}$
converges pointwise on $Y$. Now $T^{m_j}$ converges pointwise on $X$.
Indeed, $(T^{m_j}T^m x_y)(k)=x_y(m_j+m+k)$ is eventually zero
unless $m+k$ is the exceptional offset, in which case it is eventually
$f_{i_j}(y)$. Points with at most one nonzero coordinate converge
under these shifts to the zero sequence. Allowing repetitions, every sequence of powers
has a pointwise convergent subsequence. Applying
Theorem~\ref{f:sub-fr} to the translates of each $f\in C(X)$ gives
tameness by Theorem~\ref{t:tame-f}.

We recall the necessary part of the clopen set criterion for WRN
compacta \cite[Theorem~21]{AMP22} (for the formulation with
generators see \cite[Proposition~3.2]{AMP}).
If a compact space $K$ is WRN,
its clopen sets are a countable union of families containing no
infinite independent sequence. Indeed, by Theorem~\ref{t:WRN}(1)
for the trivial action, take a bounded point-separating tame family
$F\subset C(K)$. By Stone--Weierstrass, approximate each clopen
characteristic function uniformly within $1/3$ by a rational
polynomial in finitely many members of $F$. Group the clopen sets
by the polynomial used, including its arity. In each group every
sequence of approximants has a pointwise convergent subsequence by
Theorem~\ref{f:sub-fr}, applied successively to the inputs.
Independence would allow the corresponding characteristic functions
to alternate at a single point, by compactness, a contradiction.

Suppose $E=E(X)$ is WRN and write its clopen algebra as
$\bigcup_n\mathcal A_n$ as above. For $y\in\omega^\omega$ put
\[
 U_y=\{p\in E:(px_y)(0)=1\},\qquad
 D_n=\{y\in\omega^\omega:U_y\in\mathcal A_n\}.
\]
The $U_y$ are clopen by pointwise convergence, and the $D_n$ cover
$\omega^\omega$. By the Baire category theorem one of their closures
contains a nonempty cylinder $[s]\cap\omega^\omega$. For this $n$ and each
$k\in\omega$ choose $y_k\in D_n$ extending $s$ with $y_k(|s|)=k$.
For disjoint finite $I,J\subset\omega$ choose $i$ with $f_i=f_{s,I}$.
Then
\[
 (T^{2^i}x_{y_k})(0)=f_{s,I}(y_k)=\ch_I(k).
\]
Thus $T^{2^i}$ belongs to $U_{y_k}$ for $k\in I$ and misses it for
$k\in J$. This gives an independent sequence in $\mathcal A_n$,
a contradiction.
\end{proof}

By Theorem~\ref{tame-eq} the subshift in Theorem~\ref{t:nonWRN-E}
admits a strong representation on a separable Rosenthal space.
By Theorem~\ref{t:EisAdmis} its enveloping semigroup is admissible.
Thus it embeds in the weak$^*$
bidual ball of a separable Rosenthal space, although it embeds in
no weak$^*$ dual ball of a Rosenthal space.

\sk

\begin{cor} \label{c:DLPisFr}
	Let $X$ be a compact space and $F \subset C(X)$ a bounded family. If
	$F$ has DLP on $X$ then $F$ is a fragmented family.
\end{cor}
\begin{proof}
By Fact~\ref{f:GrothDLP}(2), $K=\cls_p(F)$ is compact and
$K\subseteq C(X)$. Apply Lemma~\ref{l:FrFa}(1) to the separately
continuous evaluation on $K\times X$ (cf.~Theorem~\ref{t:general}(2),(3)
and Fact~\ref{f:Asp}(4)).
\end{proof}

\begin{remark} \label{r:stable-Gr}
Let $(X,d)$ be a bounded metric space. Write $\widehat d_a$ for
the continuous extension of $d_a(x)=d(a,x)$ to Gromov's compactification
$\g X$ (Definition~\ref{d:Gr-comp}). Suppose $d$ is stable, i.e.,
has the DLP. Then $F=\{\widehat d_a:a\in X\}$ has the DLP on the
dense subset $X$ of $\g X$, hence is relatively weakly compact
by Fact~\ref{f:GrothDLP}(1). In particular, $F$ is fragmented and
reflexively representable by Corollary~\ref{c:DLPisFr} and
Theorem~\ref{t:general}(3).

If a topological group $G$ acts continuously by isometries, then
$\g X$ is a $G$-compactification by Theorem~\ref{t:Gr-comp}. Indeed,
$\widehat d_a g=\widehat d_{g^{-1}a}$ and
$\|\widehat d_a g-\widehat d_a h\|_\infty\leq d(g^{-1}a,h^{-1}a)$.
Since $F$ separates points, Theorem~\ref{t:WRN}(3) gives a proper
strongly continuous reflexive representation of $(G,\g X)$
(cf.~Theorem~\ref{t:WAP} for pointed spaces).

This construction also gives a proof of Kalton's theorem
\cite[Theorem~2.1]{Kalt} that every stable metric space admits a
strong uniform embedding into a reflexive space. First let $d\leq1$
and take $\a(x)=j^*\delta_x\in V^*$ as in the proof of
Theorem~\ref{t:general}(3). Since $\rho_F(x,y)=d(x,y)$ on $X$ (use
$d_x$ and the triangle inequality), Exercise~\ref{ex:DFJP-distance}
gives, for $n\geq1$,
\[
d(x,y)\leq\|\a(x)-\a(y)\|\leq 2^n d(x,y)+2^{1-n}.
\]
For $x\ne y$ choose $n$ with $d(x,y)^{-1/2}<2^n\leq 2d(x,y)^{-1/2}$.
Then $\|\a(x)-\a(y)\|\leq 4\sqrt{d(x,y)}$.

For an arbitrary stable $d$ put $d_k=\min\{1,2^{-k}d\}$, $k\in\Z$.
Each $d_k$ is stable. Indeed, suppose both iterated limits of
$d_k(x_i,y_j)$ exist. If one is less than $1$, say the limit in
$i$ of the row limits, then for all sufficiently large $i$ we have
$d(x_i,y_j)<2^k$ for all sufficiently large $j$ depending on $i$.
One such row bounds the sequence $(y_j)$, hence $(x_i)$ is bounded
as well. By diagonal selection in the bounded matrix $d(x_i,y_j)$
pass to subsequences on which both iterated limits exist. They agree
by stability, and truncation preserves their equality. The case of
two limits equal to $1$ is immediate.

Take the above maps $\a_k$ for $d_k$, fix $o\in X$ and put
\[
 \Phi(x)=\big(2^{k/4}(\a_k(x)-\a_k(o))\big)_{k\in\Z}
 \quad\text{in}\quad \Big(\bigoplus_{k\in\Z} V_k^*\Big)_{\ell_2}.
\]
Indeed, if $2^m\leq r=d(x,y)<2^{m+1}$, the $m$-th term gives the
lower bound in
\[
 2^{m/2}\leq\|\Phi(x)-\Phi(y)\|^2
\leq 16\Big(\sum_{k\leq m}2^{k/2}
+r\sum_{k>m}2^{-k/2}\Big)\leq C\sqrt r .
\]
Taking $y=o$ proves summability. Thus $\|\Phi(x)-\Phi(y)\|$ is
comparable to $d(x,y)^{1/4}$ and the range space is reflexive.

For an arbitrary bounded metric one can read off the two other
representability properties of $F$ from finite configurations in $X$.
By Theorems~\ref{t:general} and~\ref{f:sub-fr}, $F$ is Rosenthal
representable iff there are no $a_n\in X$ and $r<s$ for which
every finite pattern of inequalities $d(a_n,x)<r$ or $d(a_n,x)>s$
is realized by some $x\in X$. Indeed, independence can be tested
on the dense subset $X$ of $\g X$ (Lemma~\ref{l_1}(3)).

Similarly, $F$ is Asplund representable iff there is no binary tree
of centers $a_\sigma\in X$ and thresholds $r_\sigma\in\R$,
$\sigma\in\{0,1\}^{<\omega}$, with the following property for some
fixed $\eps>0$. For every finite binary word $b$ there is an $x\in X$
satisfying, for each proper prefix $\sigma$ of $b$,
\[
d(a_\sigma,x)<r_\sigma\ \text{if the next digit is }0,\qquad
d(a_\sigma,x)>r_\sigma+\eps\ \text{if it is }1.
\]
Indeed, if $F$ is not fragmented, on some nonempty closed subset of
$\g X$ every nonempty relatively open piece admits a member of $F$
with oscillation $>2\eps$ for some fixed $\eps>0$. Split each piece
recursively by the above strict inequalities for this member. Density
of $X$ realizes every finite pattern along a branch. Conversely, given
such a tree, compactness of $\g X$ gives a point for each infinite
branch satisfying the corresponding non-strict inequalities for the
extended distances. The resulting profiles on the countable set of
centers are pairwise $\eps$-separated in the sup norm. Apply
Theorems~\ref{t:countDetermined} and~\ref{t:general}(2).
\end{remark}

\sk

\begin{lem} \label{l_1} \cite[Lemma~7.9]{GM-Event-tame16},
\cite[Lemma~6.4, arXiv version]{GM-MoreTame18}
Let $q\colon X_1\to X_2$ be a map and $(f_n)$ a bounded sequence
of real valued functions on $X_2$.
\ben
\item Independence of $(f_n\circ q)$ implies independence of $(f_n)$.
\item If $q$ is onto, the converse holds.
\item For continuous $f_n$ on a topological space $X_2$, the converse
also holds whenever $q(X_1)$ is dense in $X_2$.
	\een
\end{lem}
\begin{proof}
A finite pattern for $(f_n\circ q)$ is precisely a pattern for
$(f_n)$ realized in $q(X_1)$. In (3) every nonempty set defined
by finitely many strict inequalities is open and meets $q(X_1)$.
\end{proof}

\begin{cor} \label{c:t}
For any map $q\colon X_1\to X_2$ the pullback $q^*F$ of a tame
family $F$ on $X_2$ is tame. If $q$ is onto, the converse holds.
\end{cor}

\sk

Let $f: X \to Y$ be a function between topological spaces. We denote by $cont(f)$ and $disc(f)$ the points of continuity and discontinuity for $f$
respectively.

\begin{defin} \label{d:EvCont}
Let $F$ be a family of functions on $X$. We say that $F$ is:
\ben
\item \emph{Strongly almost continuous}
if for every $x \in X$
we have $x \in cont(f)$  for
almost all $f \in F$ (i.e. with the exception of at most a finite set of elements
which may depend on $x$).
\item
\emph{Almost continuous}
if for every countably infinite subset $F_1\subset F$ there exists an
infinite subset $F_2 \subset F_1$ such that $F_2$ is strongly almost continuous on $X$.
\een
\end{defin}

\begin{ex} \label{ex:event} \
\ben
\item Let $G$ act on $X$ by homeomorphisms, $G_0\leq G$
a
subgroup and $f: X \to \R$
a function such that
$$
G_0x \cap disc(f) \ \text{and} \ St(x) \cap G_0 \ \  \text{are \ finite}  \ \forall x \in X,
$$
where $St(x) \leq G$ is the stabilizer subgroup of $x$.
Then $fG_0$ is strongly almost continuous. Indeed,
$disc(fg)=g^{-1}disc(f)$. For each $y\in G_0x\cap disc(f)$ the
set $\{g\in G_0:gx=y\}$ is a coset of $G_0\cap St(x)$. Thus only
finitely many $g\in G_0$ give a discontinuity of $fg$ at $x$.
\item
A sufficient condition for (1) is that
$disc(f)$ is finite and $St(x) \cap G_0$ is finite \ $\forall x \in X$. %
\item As a particular case of (2)
we have the following example.
For every compact group $G$ and a function $f: G \to \R$ with finitely many discontinuities,
$fG_0$ is strongly almost continuous on $X=G$ for every subgroup $G_0$ of $G$.
\een
\end{ex}

\begin{thm} \label{2811}
\emph{(cf.~\cite[Theorem~7.14]{GM-Event-tame16} and
\cite[Theorem~6.8, arXiv version]{GM-MoreTame18})}
Let $X$ be compact and $F$ a bounded almost continuous family of
real valued functions on $X$. Suppose that every sequence in $F$
has a subsequence converging pointwise on $X\setminus C$ for some
countable $C\subset X$ depending on the sequence. Then $F$ is tame.
\end{thm}

\begin{proof}
Suppose $(f_n)$ is independent in $F$, with thresholds $a<b$.
Pass to a subsequence converging pointwise off a countable set $C$.
By boundedness and diagonal selection on $C$, a further subsequence
converges pointwise on all of $X$. The functions are distinct, so
by almost continuity we can pass once more to a strongly almost
continuous subsequence. Relabel it as $(f_n)$. Independence persists.

By independence the closed sets
\[
 \overline{f_{2n}^{-1}(-\infty,a)},\qquad
 \overline{f_{2n+1}^{-1}(b,\infty)},\qquad n\geq1,
\]
have the finite intersection property. Take $x$ in their intersection
by compactness. All but finitely many $f_n$ are continuous at $x$.
Hence $f_{2n}(x)\leq a<b\leq f_{2n+1}(x)$ for all sufficiently
large $n$, contradicting pointwise convergence.
\end{proof}

Almost continuity cannot simply be omitted. On the one-point
compactification of the discrete space of finite subsets of $\N$ put
$f_n(A)=\ch_A(n)$ and $f_n(\infty)=0$. These functions are Baire~1
by truncation to finite supports, and converge pointwise to zero.
They are independent, since every finite pattern is realized by a
finite set, and all are discontinuous at $\infty$.

\begin{thm} \label{c:2811}
Let $X$ be a compact metric space,
and $F$ a bounded family of real valued functions on $X$ such that $F$ is almost continuous.
Assume that $\cls_p(F) \subset \B_1(X)$.
Then $F$ is a tame family.
\end{thm}
\begin{proof}
By boundedness, ${\cls}_p(F)$ is compact. It is Rosenthal, hence
Fr\'echet by Theorem~\ref{f:BFTusual}(1), and therefore sequentially
compact \cite[Theorem~3.10.31]{Eng}. Apply Theorem~\ref{2811}
with $C=\emptyset$.
\end{proof}

\begin{thm} \label{t:tame-typeOften}
\emph{(cf.~\cite[Theorem~7.16]{GM-Event-tame16} and
\cite[Theorem~6.10, arXiv version]{GM-MoreTame18})}
\ben
\item Let $X$ be a compact metric $S$-space, $S_0$
a subsemigroup of $S$.  Let $f: X \to \R$
be a bounded function such that $\cls_p(fS_0) \subset \B_1(X)$
and  with $fS_0$ almost continuous.
Then $fS_0$ is
a tame family.

\item Let $X$ be a compact metric $G$-space, $G_0\leq G$ a subgroup
and $f\colon X\to\R$ a bounded function with finitely many points
of discontinuity. Suppose $(G_0,X)$ is tame, $G_0\cap St(x)$ is
finite for every $x\in X$, and $p^{-1}(disc(f))$ is countable for
every $p\in E(G_0,X)$. Then $fG_0$ is a tame family. In particular,
the last hypothesis holds if all these $p$ have countable fibers.

\item Let $K$ be a compact metric group, $h\colon G_0\to K$ a group
homomorphism and $f\colon K\to\R$ a bounded function with finitely
many discontinuities. Then the family of functions
$x\mapsto f(h(g)x)$, $g\in G_0$, is tame.

\item More generally, let $S$ act on $X$, $f\colon X\to\R$ be bounded
and $h\colon L\to S$ a homomorphism from a discrete monoid. Suppose
$f h(L)=\{x\mapsto f(h(s)x):s\in L\}$ is a tame family on $X$, as in (3), or under
the hypotheses of (1) or (2) when the image lies in $S_0$ or
$G_0$, respectively.
Then for every $z\in X$ the coding function
$\varphi=m(f,z)\colon L\to\R$, $\varphi(t)=f(h(t)z)$, is tame.
The shift system $X_\varphi={\cls}_p(L\varphi)$, with
$(s\omega)(t)=\omega(ts)$, is tame. For finite range this is a
symbolic subshift.

\een
\end{thm}
\begin{proof} (1) Apply Theorem \ref{c:2811}.

(2) By Example~\ref{ex:event}(2), $fG_0$ is strongly almost
continuous. Given any sequence $(fg_n)$ in $fG_0$, pass to a
subsequence with $g_n\to p$ pointwise, since $E(G_0,X)$ is a
Rosenthal compactum by Theorem~\ref{D-BFT}, hence sequentially
compact as in Theorem~\ref{c:2811}. Then $f(g_nx)\to f(px)$ off
the countable set $C=p^{-1}(disc(f))$. Theorem~\ref{2811} applies.

(3) Apply (2) to the image subgroup $H=h(G_0)$ acting by left
translations. Its action is free and equicontinuous, and every
element of $E(H,K)$ is translation by an element of $\overline H$,
hence bijective.

(4) Put $q_z(t)=h(t)z$. Since
\[
 (\varphi s)(t)=\varphi(st)=f(h(s)h(t)z),
\]
the family $\varphi L$ is tame by Lemma~\ref{l_1}(1), applied to
$q_z$. Let $e(\omega)=\omega(1_L)$ on $X_\varphi$. Pulling $eL$
back along $t\mapsto t\varphi$ gives precisely $\varphi L$, since
$(es)(t\varphi)=\varphi(st)$. By Lemma~\ref{l_1}(2),(3) and density
of $L\varphi$, $eL$ is tame on $X_\varphi$. It separates points, so
Theorem~\ref{t:WRN}(1) gives a strong Rosenthal representation of
this compact shift system. In particular the system is tame and
$\varphi(s)=e(s\varphi)$ is a tame function on $L$. Equivalently,
$\varphi(s)=\langle vs,\psi\rangle=\langle v,s\psi\rangle$ for a
Rosenthal co-representation as in Theorem~\ref{t:matTame}.
\end{proof}

\sk
\section{Banach representations of right topological semigroups and affine systems}
\label{s:appl}

We study representations of compact right topological semigroups in the
enveloping semigroup $\E(V)$ of a Banach space $V$.
We follow \cite[\S8, arXiv version]{GM-AffComp13}.
As an application we obtain a generalization
of the compact case of a theorem of R.~Ellis \cite{EllisThm}.

\subsection{Tame representations}
\label{s:TameRepr}

\begin{thm} \label{t:Ros-E} \
	\ben
	\item
	Every weakly continuous representation $(h,\a)$ of an
	$S$-space $X$ on a Rosenthal Banach space is E-compatible.

	\item
	If the representation in (1) is $w^*$-generating
	then the representation is strongly E-compatible.
	\een
\end{thm}

\begin{proof}
(1) Put $Y=\overline{\a(X)}^{w^*}$. By Haydon's theorem
(Theorem~\ref{f:RosFr}(5)),
\[
\overline{\operatorname{co}}^{w^*}Y
=\overline{\operatorname{co}}^{\|\cdot\|}Y.
\]
Apply Lemma~\ref{norm-cl}(1).

(2) Now use Lemma~\ref{norm-cl}(2).
\end{proof}

\begin{thm} \label{t:tame is inj}
	\emph{(K\"ohler \cite[Theorem~5.3]{Ko} for a single transformation
	of a compact metric space, Glasner \cite[Theorem~1.5]{Gl-tame}
	for metrizable group systems)}
	Every tame compact %
	$S$-space $X$ is injective.
	Hence, every affine $S$-compactification of a tame system is E-compatible.
\end{thm}
\begin{proof}
By Proposition~\ref{p:tame-is-wruc2}(2), $X$ is WRUC-compatible.
To verify Definition~\ref{d:inj}(3), write $f\in C(X)$ as
$f(x)=\langle v,\a(x)\rangle$ using a weakly continuous Rosenthal
representation $(h,\a)$ (Theorem~\ref{t:FunctRepr}). For $\mu\in P(X)$
let $\psi$ be the barycenter of $\a_*\mu$. By Haydon's theorem
(Theorem~\ref{f:RosFr}(5)), $\psi$ belongs to the norm closed convex
hull of $\a(X)$. Hence
\[
m(f,\mu)(s)=\int_X f(sx)\,d\mu(x)=\langle vs,\psi\rangle
\]
is a uniform limit on $S$ of convex combinations of $m(f,x)$,
$x\in X$, since $\|vs\|\leq\|v\|$. Now $P(X)$ spans $C(X)^*$.

For an arbitrary affine $S$-compactification $\gamma\colon X\to Q'$
the factor $\gamma(X)$ is tame by Lemma~\ref{l:both}(1), hence
injective by the first assertion. Apply Definition~\ref{d:inj}(4)
to the faithful affine compactification $\gamma(X)\hookrightarrow Q'$.
\end{proof}

\begin{thm} \label{t:tame-sc-case}
	Let $\nu\colon  S \to P$ be a right topological semigroup compactification.
	If $P$ is tame (e.g., HNS, semitopological, or metrizable, by Lemma~\ref{t:F}),
	then the $S$-system $P$ is injective and the algebra of the
	compactification $\nu$ is introverted (in particular, $\nu$ is an operator compactification).
\end{thm}
\begin{proof}
By Lemma~\ref{l:both}(3), $P$ is a tame $S$-system, hence injective by
Theorem~\ref{t:tame is inj}. The first implication in the proof of
Theorem~\ref{t:introv<->inj} gives introversion. Now apply
Theorem~\ref{t:conditions-new}.
\end{proof}

\begin{thm} \label{m-intro to intro} (cf.~\cite[Theorem~8.4, arXiv version]{GM-AffComp13})
Let $V\subseteq C(S)$ be an m-introverted Banach $S$-subalgebra.
If $V\subseteq\Tame_{s.c}(S)$ (e.g., if $V$ is separable), then
$V$ is introverted. In particular, the algebras
$\Tame_{s.c}(S)$, $\Asp_{s.c}(S)$, $\WAP(S)$ and their intersections
with $\RUC(S)$ are introverted.
\end{thm}
\begin{proof}
Let $\nu\colon S\to P$ be the corresponding semigroup compactification.
For $F\in C(P)$ put $f=F\circ\nu$. The cyclic systems $P_F$ and $S_f$
coincide since $\nu(S)$ is dense in $P$. Hence $P_F$ is tame by
Lemma~\ref{l:classes}(1). Thus $F\in\Tame_{s.c}(P)$ for every $F\in C(P)$,
so $(S,P)$ is tame and therefore injective by Theorem~\ref{t:tame is inj}.

Identify $C(P)$ with $V$ via $\nu^*$. For every $p\in P$ the function
$s\mapsto F(\nu(s)p)$ belongs to $V$ by m-introversion. Hence
$m(C(P),P)\subseteq V$. By Definition~\ref{d:inj}(3) we get
$m(C(P),C(P)^*)\subseteq V$, as required.

If $V$ is separable, then $V\subseteq\Asp_{s.c}(S)\subseteq
\Tame_{s.c}(S)$ by Proposition~\ref{p:metrAlg} and Lemma~\ref{l:ourclasses}.
The six algebras in the assertion are m-introverted by
Remark~\ref{r:univ} and Lemma~\ref{l:classes}(1).
\end{proof}

\subsection{Banach representation of enveloping semigroups}\label{s:repr-E}

Another attractive direction here is the study of representations of compact right topological semigroups. This direction is closely related
to affine compactifications of dynamical systems, \cite{GM-AffComp13}.

By Theorem \ref{t:tame2} the semigroup $\E(V)$ is tame for every Rosenthal space $V$.  %
We now show that, in the converse direction, every tame (respectively, HNS)
semigroup $P$, or equivalently, every enveloping semigroup of a tame (respectively, HNS) system, admits a faithful
representation %
on a Rosenthal (respectively, Asplund) Banach space $V$.
The reflexive case is Theorem~\ref{f:sem-in-ref}.

\filbreak
\begin{thm} \label{t:Srepr} \emph{(Enveloping semigroup representation theorem)}\nopagebreak
	\begin{enumerate}
		\item
		Let $P$ be a tame %
		semigroup.
		Then there exist a Rosenthal Banach space $V$ and a
		$\Lambda(P)$-admissible
		embedding of $P$ into $\E(V)$.
		\item
		If $P$ is a HNS-semigroup  %
		then there is a
		$\Lambda(P)$-admissible
		embedding of $P$ into $\E(V)$ where $V$ is an Asplund Banach space.
		\item
		If $P$ is a compact semitopological semigroup
		then there is
		an
		embedding of $P$ into $\Theta(V)=\E(V^*)$
		where $V$ is a reflexive Banach space.
	\end{enumerate}
\end{thm}
\begin{proof}
For (1) and (2) we may assume that $P$ is a monoid. Indeed, adjoining
an isolated identity preserves admissibility and both fragmentation
conditions of Definition~\ref{d:sem2}. On $P$ we add only the identity
map to the family of translations, and the new point is isolated.
Restrict the resulting embedding of $P^1$ to $P$, observing that
$\Lambda(P)\subseteq\Lambda(P^1)$ (cf.~Remark~\ref{r:env=crtadm}).

Put $S=\Lambda(P)$ and let $j\colon S\hookrightarrow P$ be the
inclusion of this dense submonoid.
The action of $S$ on $P$ is separately continuous and is tame
(respectively, HNS) by Lemma~\ref{l:both}(3)
(respectively, Lemma~\ref{l:HNS-prop}(3)).

As in Theorem~\ref{t:Bomba}(1), take a point-separating family
of weakly continuous representations
\[
h_i\colon S\to\Theta(V_i)^{op},\qquad
\a_i\colon P\to B_{V_i^*}\qquad(i\in I)
\]
on Rosenthal (respectively, Asplund) spaces. More precisely, apply
the construction in Theorem~\ref{t:general} to the orbits $fS$,
$f\in C(P)$, rescaling the dual maps if necessary. By
Lemma~\ref{l:generating}(2) each representation is generating.
Hence it is strongly E-compatible by Theorem~\ref{t:Ros-E}(2).
In fact, by Haydon's theorem (Theorem~\ref{f:RosFr}(5)),
\[
\overline{\operatorname{sp}}^{\|\cdot\|}\a_i(P)=V_i^*
\qquad(i\in I).
\]

By Lemma~\ref{l:sum}, $V=(\bigoplus_{i\in I}V_i)_{\ell_2}$
is Rosenthal (respectively, Asplund) and the sum
$h(s)v=(h_i(s)v_i)_{i\in I}$ is a weakly continuous co-representation.
Consider its standard operator compactification
\[
j_K\colon S\to K=\overline{j_K(S)}\subseteq\E(V),\qquad
j_K(s)=h(s)^*|_{B_{V^*}}.
\]

\begin{claim}\label{cl:operator-equivalence}
\emph{The semigroup compactifications $j\colon S\to P$ and
$j_K\colon S\to K$ are equivalent.}
	\end{claim}

\nt\emph{Proof of Claim~\ref{cl:operator-equivalence}.}
Let $R$ be the closure of $\{(s,j_K(s)):s\in S\}$ in $P\times K$.
Both projections are onto. Regard each $V_i^*$ as a coordinate
subspace of $V^*$ and each $T\in K$ as a linear contraction on $V^*$
by Lemma~\ref{l:W=E}. If $(p,T)\in R$, take a net
$(s_\lambda,j_K(s_\lambda))\to(p,T)$. Right topologicity gives
\[
T\a_i(x)=\lim_\lambda\a_i(s_\lambda x)=\a_i(px)
\qquad(x\in P,\ i\in I),
\]
where the limit is weak-star. The union of the coordinate copies
of $\a_i(P)$ has norm-dense linear span in $V^*$. Thus $p$ determines
$T$. Conversely, $T\a_i(e)=\a_i(p)$ for every $i$, so $T$ determines
$p$. By compactness $R$ is the graph of a homeomorphism $u\colon P\to K$
extending $j_K$. For $s\in S$ and $q\in P$, continuity of both left
translations gives $u(sq)=j_K(s)u(q)$. Right continuity now gives
$u(pq)=u(p)u(q)$ for all $p,q\in P$. This proves the claim.

Since $u(S)=j_K(S)\subseteq\Lambda(\E(V))$ by
Lemma~\ref{l:W=E}(3), the embedding is $\Lambda(P)$-admissible.
For (3) apply Theorem~\ref{f:sem-in-ref}.
\end{proof}

\begin{cor}\label{c:nonWRN-EV}
There exists a separable Rosenthal Banach space $V$ such that
$\E(V)$ is a Rosenthal compactum which is not WRN.
\end{cor}
\begin{proof}
Let $X$ be the tame binary subshift of Theorem~\ref{t:nonWRN-E}.
The translates of $f(x)=x(0)$ form a point-separating tame family.
The construction in Theorem~\ref{t:general} gives a proper
representation of $(\Z,X)$ on a separable Rosenthal space $V$.
It is generating by Lemma~\ref{l:generating}(2), hence strongly
E-compatible by Theorem~\ref{t:Ros-E}(2). Thus
$E(X)\hookrightarrow\E(V)$ by Lemma~\ref{l:E-compatible}.
By Theorems~\ref{t:tame2} and~\ref{t:W=Ros-c}, $\E(V)$ is a tame
semigroup and its underlying space is a Rosenthal compactum.
If it were WRN, so would be its closed subspace $E(X)$, contradicting
Theorem~\ref{t:nonWRN-E}.
\end{proof}

\begin{thm} \label{gen-Ellis}
	\emph{(A generalized Ellis' theorem)}
	Every tame compact admissible right topological \underline{group} $P$ is a topological group.
\end{thm}
\begin{proof}
	By Theorem \ref{t:Srepr} there exists a
	$\Lambda(P)$-admissible
	embedding of $P$ into $\E(V)$ for some Rosenthal Banach space $V$.
	For $a\in\Lambda(P)$ the continuous bijection $\lambda_a$ of $P$
	is a homeomorphism by compactness. Hence $\lambda_{a^{-1}}$ is
	continuous and $G=\Lambda(P)$ is a subgroup. Give $G$ the discrete
	topology and apply Theorem~\ref{p:not-E-gr} to the semigroup
	compactification $G\hookrightarrow P$.
\end{proof}

Since every compact semitopological semigroup is tame
(Lemma~\ref{t:F}), the compact case of Ellis' theorem
(Theorem~\ref{t:Ellis}) follows from Theorem~\ref{gen-Ellis}.
The proof above uses the affine distal argument of
Theorem~\ref{p:not-E-gr}.

Combining Corollary~\ref{c:FrechetSisTame} with
Theorem~\ref{gen-Ellis} we obtain the following result of Glasner
and Megrelishvili \cite[Corollary~8.8, arXiv version]{GM-AffComp13}.

\begin{cor}  \label{c:small}
	Let $P$ be a compact admissible right topological group.
	Assume that $P$, as a topological space, is Fr\'{e}chet.
	Then $P$ is a topological group.
\end{cor}

In particular this holds in each of the following cases:
\ben
\item \emph{(Moors \& Namioka \cite{MN})} $P$ is first countable.
\item
\emph{(Namioka \cite{Na72}, Ruppert \cite{Rup-73})}
$P$ is metrizable.
\een

Subsequently Reznichenko proved that $w(P)=\pi\chi(P)$ for
compact admissible right topological groups
\cite[Theorem~2 and Corollary~1, arXiv version]{Rezn-CHART}.
In particular, countable tightness or even countable $\pi$-character
implies metrizability. By Corollary~\ref{c:small} such a group is
a metrizable topological group.

\sk
\begin{cor} \label{Gl-Gen}
	\emph{(Glasner \cite[Corollary~1.8]{Gl-tame} for metrizable $X$)}
	A distal minimal
	(not necessarily metrizable) compact $G$-system is tame
	if and only if it is equicontinuous.
\end{cor}
\begin{proof}
	Equicontinuity implies HNS and hence tameness by Lemma~\ref{l:ourclasses}.
	Conversely, suppose that $X$ is tame. By distality $E=E(X)$ is
	a group (Theorem~\ref{t:E}(2), \cite[Theorem~1]{Ellis58}).
	It is a tame semigroup by Lemma~\ref{l:both}(2).
	By Theorem \ref{gen-Ellis} we get that $E$ is a topological group.
	By minimality, evaluation at $x_0\in X$ maps $E$ onto $X$.
	Hence $X$ is the compact coset $E$-space $E/St(x_0)$,
	so the $G$-action is equicontinuous.
\end{proof}

Let $\mathrm{D}(G)$ denote the algebra of distal right uniformly
continuous functions on $G$, i.e., those $f\in\RUC(G)$ for which
the cyclic $G$-system $G_f$ is distal.
\begin{cor} \label{c:notTameF}
	$\mathrm{D}(G) \cap \mathrm{Tame}(G) = \mathrm{AP}(G)$ for every
	topological group $G$.
\end{cor}
\begin{proof}
	Let $f\in\mathrm{D}(G)\cap\Tame(G)$. The cyclic system $G_f$
	is distal and tame (Lemma~\ref{l:classes}(1)). It is minimal
	(cf.~\cite[p.~196]{BJM}). Indeed $E(G_f)$ is a group and
	for every $y=pf\in G_f$ we have $f=p^{-1}y\in\overline{Gy}$.
	Thus $G_f$ is equicontinuous by Corollary~\ref{Gl-Gen}, so
	$f\in\AP(G)$. Conversely, an almost periodic function comes
	from an equicontinuous compact $G$-system and is distal and tame.
\end{proof}

\begin{remark} \label{notTameF} (Non-tame functions)
	\ben
	\item
	Corollary \ref{c:notTameF} implies that
	$(\mathrm{D}(G) \setminus \mathrm{AP}(G)) \subset (\mathrm{RUC}(G) \setminus \mathrm{Tame}(G))$.
	Hence every distal function on $G$ which is not almost periodic
	is non-tame. For $G=\Z$ take $f(n)=\cos(2\pi n^2\alpha)$ with
	$\alpha$ irrational. Indeed, the skew rotation
	$T(x,y)=(x+\alpha,y+2x+\alpha)$ of $\T^2$ is distal
	(compare first coordinates and then second coordinates).
	Since $T^n(0,0)=(n\alpha,n^2\alpha)$, $f$ comes from this distal
	system. For $k\ne l$, Weyl's equidistribution theorem gives
	\[
	\lim_{N\to\infty}\frac1N\sum_{n=0}^{N-1}
	|f(n+k)-f(n+l)|^2=1.
	\]
	Indeed, the nonconstant terms after expansion are cosines of
	polynomials with irrational leading coefficient in units of $2\pi$.
	Thus the translates are uniformly separated in the supremum norm.
	\item
	Any $f\in\ell_\infty(\Z)$ whose cyclic system $\Z_f$ has positive
	topological entropy or is nontrivial, minimal and weakly mixing
	is non-tame. For the first assertion use
	\cite[Propositions~3.9(2) and~6.4(2)]{KL} (every IE-pair is an
	IT-pair). For the second use \cite[Corollary~2.4]{Gl-tame}.
	\een
\end{remark}

\subsection{Banach representations of affine $S$-systems}
\label{s:aff-rep}

By Remark~\ref{r:aff-list}(4), every affine $S$-compactification
$\g\colon X\to Q$ comes, up to equivalence, from a weakly continuous
representation of $(S,X)$ on a Banach space $V$. Thus $Q$ is affinely
$S$-isomorphic to a weak$^*$ compact convex $S$-invariant subset of $V^*$.
The regular co-representation on $\g^*\mathrm{A}(Q)$ is strongly
continuous iff $S\times Q\to Q$ is jointly continuous.

In \cite[Question~8.17, arXiv version]{GM-AffComp13} we asked which
affine $S$-compactifications $\g\colon X\to Q$ with $Q$ metrizable
come from weakly continuous representations on Rosenthal, Asplund
or reflexive Banach spaces.

For the trivial action there is no obstruction even for Hilbert spaces.
Indeed, choose a sequence $(a_n)$ in the unit ball of $\mathrm{A}(Q)$
separating the points of $Q$. Then $q\mapsto (2^{-n}a_n(q))_{n\ge 1}$
is an affine embedding into $\ell_2$ by uniform convergence of the tails.

The following theorem answers this question in all three cases.
\begin{thm}\label{t:aff-rep-answer}\label{q:aff-rep}
Let $\g\colon X\to Q$ be an affine $S$-compactification with $Q$
metrizable. Put $Y=\overline{\g(X)}\subseteq Q$ and
$A_\g=\g^*\mathrm{A}(Q)$. The following conditions are equivalent.
\ben
\item $\g$ comes from a weakly continuous representation on a separable
Rosenthal (respectively, Asplund, reflexive) Banach space.
\item The $S$-system $Y$ is tame (respectively, HNS, WAP).
\item The $S$-system $Q$ is tame (respectively, HNS, WAP).
\item $A_\g\subseteq\Tame_{s.c}(X)$
(respectively, $\Asp_{s.c}(X)$, $\WAP(X)$).
\een
In (1) separability may be omitted. Under these conditions the
representation can be chosen strongly continuous
iff the action on $Q$ is jointly continuous.
\end{thm}
\begin{proof}
(1) $\Rightarrow$ (3). After rescaling, $Q$ is an $S$-subsystem of
the dual ball. Apply Theorem~\ref{t:tame2}, Theorem~\ref{t:F-semig}
or Lemma~\ref{l:refl}(5), respectively, restricting the action along $h$.
This argument does not require separability.

(3) $\Rightarrow$ (2) follows by restriction.

(2) $\Rightarrow$ (1). The compact metrizable system $Y$ affinely
generates $Q$. Apply Theorem~\ref{t:aff-rep} below to the inclusion
$Y\hookrightarrow Q$ and compose the resulting representation with $X\to Y$.
Joint continuity on $Q$ implies joint continuity on $Y$. Conversely,
a strongly continuous co-representation induces a jointly continuous
dual action on bounded invariant subsets with the weak$^*$ topology.

(2) $\Rightarrow$ (4). Every $a\circ\g$ with $a\in\mathrm{A}(Q)$
comes from $Y$. Conversely, $A_\g$ generates the compactification algebra
of $X\to Y$ by Remark~\ref{r:affAnd}(1). Thus (4) makes $Y$ a factor
of the corresponding universal compactification (Remark~\ref{r:univ}).
Use Lemmas~\ref{l:both} and~\ref{l:HNS-prop}. For WAP observe that
isometric pullback along a factor map preserves and reflects relative
weak compactness of the orbits.
\end{proof}

\begin{thm} \label{t:aff-rep}
	\emph{(A representation theorem for $S$-affine compactifications)}
	\cite[Theorem~8.18, arXiv version]{GM-AffComp13}
	Let $X$ be a tame (HNS, WAP) compact metric $S$-system. Then every $S$-affine compactification $\g\colon X \to Q$ comes
	from a weakly continuous representation of $(S,X)$ on a separable
	Rosenthal (respectively: Asplund, reflexive) Banach space $V$, where
	$Q$ is identified with a weak$^*$ compact convex $S$-invariant subset of $V^*$.
	If $S\times X\to X$ is jointly continuous we can assume that $h$ is strongly continuous.
	If $S=G$ is a group then $h(G) \subset \Is(V)^{op} \subset \Theta(V)^{op}$.
\end{thm}
\begin{proof}
Since $Q$ is the closed convex hull of $\g(X)$, the map
\[
R\colon\mathrm{A}(Q)\to C(X),\qquad R(a)=a\circ\g
\]
is an isometry onto the closed unital $S$-invariant subspace $A_\g$
(Proposition~\ref{bar}). As $C(X)$ is separable, choose $f_n\in A_\g$
with $f_1=\mathbf{1}$, $\|f_n\|\le 2^{1-n}$ and dense linear span in $A_\g$.
Put
\[
F=\bigcup_{n\ge 1}f_n S^1,\qquad F_N=\{0\}\cup\bigcup_{n=1}^N f_n S^1.
\]
Thus $F$ contains the generators $f_n$ even if $S$ has no identity.
Each $f_n S^1$ is eventually fragmented (respectively, fragmented,
relatively weakly compact) by Theorem~\ref{t:tame-f} and the definitions
of HNS and WAP. The same holds for the finite unions $F_N$, hence also
for $F$ by Lemma~\ref{l:use-old}, since $F\subseteq F_N+2^{-N}B_{C(X)}$
for every $N$.

Apply the construction of Theorem~\ref{t:general} to $F$. We get a
separable space $V$ of the required class, a co-representation $h$ with
the stated continuity properties and a continuous linear $S$-injection
$j\colon V\to C(X)$. For the absolutely convex hull $W$ of $F$,
\eqref{F0} in the proof of Lemma~\ref{l:DFJP} gives
\[
 F\subseteq j(B_V)\subseteq 2^n W+2^{-n}B_{C(X)}\qquad(n\ge 1).
\]
Since $W\subseteq A_\g$ and $A_\g$ is closed, $j(V)\subseteq A_\g$.
Moreover, $j(V)$ is dense in $A_\g$ since it contains $F$.

Thus $J=R^{-1}j\colon V\to\mathrm{A}(Q)$ has dense range. Define
$\beta\colon Q\to V^*$ by $\langle v,\beta(q)\rangle=J(v)(q)$.
This weak$^*$ continuous affine map separates points by density, and
\[
 \langle v,\beta(sq)\rangle=J(v)(sq)=J(vs)(q)=\langle vs,\beta(q)\rangle.
\]
Hence $\beta$ is an affine $S$-embedding and
$\beta(Q)=\overline{\operatorname{co}}^{w^*}\beta(\g(X))$.
So $(h,\beta\circ\g)$ realizes the given compactification.
\end{proof}

For an arbitrary compact $S$-system $X$ of the same class it suffices
that $A_\g$ be \emph{$S$-separable}, i.e., that
$\operatorname{sp}(CS^1)$ be dense in $A_\g$ for some countable $C\subseteq A_\g$.
Indeed, adjoin $\mathbf{1}$ and rescale these generators as above.
Only density of $\operatorname{sp}(F)$ is needed. The resulting $V$ need
no longer be separable.

In particular, let $f\in\Tame_{s.c}(S)$. By Lemma~\ref{l:classes}(1)
the cyclic system $S_f$ is tame. Consider the affine compactification
$S_f\hookrightarrow Q_f=\overline{\operatorname{co}}^p S_f$
(Lemma~\ref{l:f-introtype} and Remark~\ref{r:cycl-comes}).
Its affine compactification space is $S$-generated by $\widehat e|_{S_f}$
and $\mathbf{1}$. Indeed, pullback along $S\to S_f$ identifies it
isometrically with $V_f=\overline{\operatorname{sp}}(fS^1\cup\{\mathbf{1}\})$.
Composing with $S\to S_f$ we obtain a Rosenthal representation of the
cyclic affine compactification $S\to Q_f$, strongly continuous if
$f\in\Tame(S)$.

\subsection{Symbolic systems}\label{s:symbolic-systems}

The binary \emph{Bernoulli shift system} is the cascade $(\Omega,\sigma)$,
where $\Omega=\{0,1\}^{\Z}$ and the $\Z$-action is given by
\[
 (\sigma^m\omega)_i=\omega_{i+m}\qquad(\omega\in\Omega,\ i,m\in\Z).
\]

More generally, for a
discrete group $G$ and a finite alphabet $\Delta$
the compact space $\Delta^G$ is a compact $G$-space under the action
$$G \times \Delta^G \to \Delta^G, \ \ (s \omega)(t)=\omega (ts),\ \omega \in \Delta^G, \ \ s,t \in G.$$
A closed $G$-invariant subset $X \subset\Delta^G$ defines a
subsystem $(G,X)$. Such systems are called {\em subshifts\/} or
{\em symbolic dynamical systems\/}.
Identifying $\Delta$ with a subset of $\R$, put $u(\omega)=\omega(1_G)$.
Since $(us)(\omega)=\omega(s)$, the translates of $u$ separate points.
Thus every subshift $X$ is its own cyclic system $X_u$.
It is of the form $G_\varphi=\cls_p(G\varphi)$ iff it has a transitive
point $\varphi$ (see Remark~\ref{r:cycl-comes} and
\cite[\S\S1.3--1.4]{GM-CircOrd18}).

\begin{exer}\label{ex:HNS-subshifts}
Let $X\subseteq\Delta^G$ be a subshift over a finite alphabet, where
$G$ is a discrete group. Show that the following are equivalent.
\ben
\item $X$ is HNS.
\item $X$ is scattered.
\item $\pi_A(X)=\{\omega|_A:\omega\in X\}$ is countable for every
countable $A\subseteq G$.
\een
Deduce that for countable $G$ the subshift $X$ is HNS iff $X$ is
countable. Compare Proposition~\ref{p:coding-tame}(4).
\end{exer}

\subsection{Coding functions}\label{s:coding-functions}

\begin{defin} \label{d:tametype1} \
	\begin{enumerate}
		\item
		Let $G$ act on a set $X$, let $f\colon X\to\R$ be bounded and
		let $z\in X$. No continuity is required. We define the
		\emph{coding function}
		$$
		\varphi:=m(f,z) \colon G \to \R, \ g \mapsto f(gz).
		$$
		\item
		When $G=\Z^k$ and $f(X)\subseteq\{0,1,\dots,d\}$ we say
		that $f$ is a
		\emph{$(k,d)$-code}. For each $z\in X$ this code generates
		the point transitive subshift
		\[
		 G_\varphi=\cls_p\{g\varphi:g\in G\}\subseteq\Delta^G,\qquad
		 (g\varphi)(t)=\varphi(tg),
		\]
		where $\varphi=m(f,z)$ and $\Delta=\{0,1,\dots,d\}$.

		\item
		In the particular case where
		$\chi_D\colon X \to \{0,1\}$
		is the characteristic function
		of a subset $D\subseteq X$ and $G=\Z$, we get a $(1,1)$-code.
		Write $m(D,z)=m(\chi_D,z)$.
	\end{enumerate}
\end{defin}

In what follows $G$ carries the discrete topology.
In \cite[Question~1.4]{GM-CircOrd18} we asked when a coding
function $\varphi$ is tame and, for $\varphi=m(D,z)$ and $G=\Z$,
when the subshift $\Z_\varphi$ is tame or c-ordered. The following
two propositions give criteria for these properties.

\begin{prop}\label{p:coding-tame}\label{q:coding}
Let $\varphi\colon G\to\R$ be bounded and take the pointwise closure
$G_\varphi=\cls_p(G\varphi)$ in $\overline{\varphi(G)}^{\,G}$.
The following conditions are equivalent.
\ben
\item $\varphi\in\Tame(G)$.
\item The system $G_\varphi$ is tame.
\item The right orbit $\varphi G$ contains no independent sequence.
\een
For a finite alphabet these are also equivalent to the following condition.

\nt (4) Every infinite $L\subseteq G$ contains an infinite $K$ for which
$\pi_K(G_\varphi)=\{\omega|_K:\omega\in G_\varphi\}$ is countable.
\end{prop}
\begin{proof}
Lemma~\ref{l:classes}(1) gives (1) $\Leftrightarrow$ (2).
For $u(\omega)=\omega(1_G)$ we have, as in the proof of
Theorem~\ref{t:tame-typeOften}(4),
\[
 (us)(t\varphi)=\varphi(st)=(\varphi s)(t).
\]
By Lemma~\ref{l_1}(2),(3), $(us_n)$ is independent on $G_\varphi$
iff $(\varphi s_n)$ is independent on $G$. Indeed, restrict to the
dense orbit and pull back along $t\mapsto t\varphi$. Thus (3) holds
iff $u$ is tame by Theorem~\ref{t:tame-f}. Since $uG$ separates points,
the cyclic system of $u$ is $G_\varphi$ itself, giving (2) by
Lemma~\ref{l:classes}(1).
For a finite alphabet the metric quotient for $\rho_{u,K}$ is
$\pi_K(G_\varphi)$ with the supremum metric, which is uniformly discrete.
Hence (4) is equivalent to tameness of $u$ by Theorem~\ref{t:tame-f}(5),
since it suffices to test countably infinite $L$.
\end{proof}

For $\varphi=m(D,z)$, write $Tx=1\cdot x$ for the generating
transformation and $A=\{n\in\Z:T^nz\in D\}$. By (3), $\varphi$ is
non-tame iff some infinite $L\subseteq\Z$ satisfies
\[
 \bigcap_{i\in I}(A-i)\ \cap\
 \bigcap_{j\in J}\bigl(\Z\setminus(A-j)\bigr)\ne\varnothing
\]
for all disjoint finite $I,J\subseteq L$. Indeed these are exactly
the binary patterns on finite subsets of $L$ realized by translates.
See \cite[Theorem~5.5 and Remark~7.11]{GM-Event-tame16} and
\cite[Theorems~4.7 and~5.1(2), arXiv version]{GM-MoreTame18}.

For the definition of tame functionals and an application of
Proposition~\ref{p:coding-tame}(4) see \S\ref{s:tame-functionals}.

\begin{prop}\label{p:coding-order}
For a binary bisequence $\varphi$ put $O=\Z\varphi$ and
$B_n(x)=x|_{[-n,n]}$. The subshift $\Z_\varphi$ is c-ordered iff $O$
admits a shift-invariant circular order with the following property.
For each $n\ge 0$ there is an $m\ge n$ such that the orientation
of a triple $x,y,z\in O$ with $B_n(x),B_n(y),B_n(z)$ pairwise distinct
is determined by $B_m(x),B_m(y),B_m(z)$.
\end{prop}
\begin{proof}
In $\Z_\varphi^3$ the triples with pairwise distinct restrictions to $[-n,n]$
form a compact open set. For a compatible circular order the orientation
is continuous there by Lemma~\ref{c-isclosed}. A finite cover by
cylinder sets of constant orientation gives the required $m$.

Conversely, any three distinct points have pairwise distinct restrictions
to $[-n,n]$ for some $n$. Approximate the triple by triples from $O$. Their
orientation is eventually constant, independently of the approximation,
by the condition for this $n$. This defines a locally constant orientation
on distinct triples. The circular order axioms and shift invariance
follow by simultaneously approximating the finitely many points involved.
Thus the arcs are open in the subshift topology, which equals the
Hausdorff interval topology by compactness (Proposition~\ref{Hausdorff}).
The case of at most two points is immediate.
\end{proof}

Without isolated points the c-ordered binary subshifts of
Proposition~\ref{p:coding-order}
are split irrational rotations (see \cite[Theorem~6.1]{GM-CircOrd18}
and Remark~\ref{r:add} below). With isolated points a qualification
is needed in \cite[Proposition~6.6]{GM-CircOrd18}. For example, take
$\varphi=\chi_{\{n\in\Z:n\ge 0\}}$. Its orbit closure consists of the
orbit and the two constant sequences. In the order of the shifts with
these two endpoints it is a compact linearly ordered system, hence
c-ordered by Proposition~\ref{inclusion}. It has two fixed points.
It cannot be a factor of the system $\T_{\T}\cup\Z$ of that proposition.
Indeed, the double circle is minimal and the orbit of each isolated
power is dense, so this system has a unique minimal subset, a property
inherited by factors.

\begin{remarks} \label{r:codes} \
	\ben
	\item Every binary bisequence $\varphi$ can be encoded as $m(D,0)$.
	Take the translation action on $X=\Z$ and $D=\varphi^{-1}(1)$.
	\item By Theorem~\ref{t:matTame} (see also
	\cite[Theorem~6.12]{GM-rose12}), a coding bisequence $c\colon\Z\to\R$
	is tame iff it is a generalized matrix coefficient of a Rosenthal
	space representation. That is, there are a Rosenthal Banach space
	$V$, a surjective linear isometry $\sigma\in\Is(V)$, $v\in V$ and
	$\psi\in V^*$ such that, writing $vn=\sigma^n(v)$,
	\[
	c_n=\langle vn,\psi\rangle=\langle v,n\psi\rangle
	=\psi(\sigma^n(v))\qquad(n\in\Z).
	\]
	Passing to the closed linear span of the orbit of $v$ and restricting
	$\psi$, we may take $V$ separable.
	\een
\end{remarks}

A binary bisequence $\varphi$ is \emph{Sturmian} if it is recurrent
and has complexity $p(n)=n+1$ for every $n\ge 1$. Here $p(n)$ counts
the distinct blocks of length $n$ in $\varphi$. Recurrence here means
that each finite block occurring in $\varphi$ occurs arbitrarily far
to the right (compare \hyperref[s:Gl-Weiss]{norm recurrence in the examples of Glasner and Weiss}).

\begin{defin} \label{d:StCode}
	Let $R_\a(z)=z+\a\pmod 1$ be an irrational rotation of
	$\T=\R/\Z$, where $0<\a<1$. Identify $\T$ with $[0,1)$.
	For $0<t<1$ put $P_0=[0,t)$ and $P_1=[t,1)$. Given $z\in\T$,
	define the binary bisequence $\varphi=m(D,z)$, $D=P_1$, by
	\[
	 \varphi(n)=i\quad\Longleftrightarrow\quad R_\a^n(z)\in P_i
	 \qquad(i=0,1,\ n\in\Z).
	\]
	These are called \emph{Sturmian like codings}.
	For $t=1-\a$ we get the classical lower Sturmian coding
	\[
	 \varphi(n)=\lfloor z+(n+1)\a\rfloor-\lfloor z+n\a\rfloor.
	\]
	Using $D=(1-\a,1]$ modulo $1$ gives the upper coding,
	with ceilings in place of floors.
	For $\a=(\sqrt{5}-1)/2$, $t=1-\a$ and $z=0$ the lower
	coding gives the \emph{Fibonacci bisequence}.

	The subshift $\Z_\varphi$ of a Sturmian bisequence is called a
	\emph{Sturmian dynamical system}. Similarly one defines
	\emph{Sturmian like systems}.
\end{defin}

Indeed, for the lower coding the blocks of length $n$ are constant
on the $n+1$ half-open arcs cut out by $-j\a$ ($0\le j\le n$).
They are distinct since their partial sums determine all
$\lfloor z+j\a\rfloor$ for $1\le j\le n$. The upper coding gives
the same blocks by taking left limits. Every positive semi-orbit
meets the interior of each arc infinitely often. See also
\cite[Definition~1.6, Theorem~5.3 and Remark~5.4]{GM-CircOrd18}
and Theorem~\ref{t:multi} below.

Every Sturmian system is minimal. Indeed, suppose a nonempty proper
subshift $Y\subset\Z_\varphi$ omits a block $w$ of $\varphi$.
For each $n\ge |w|$ exactly one block of length $n$ has two right
extensions by a letter, since $p(n+1)-p(n)=1$. This block occurs in
$Y$. To see this, start at an occurrence in $\varphi$ of an $n$-block
of $Y$ and move to the right until the first $n$-block outside the
language of $Y$, which exists by recurrence of $w$. The preceding
block admits both the observed extension and one in $Y$.
Thus every block beginning with $w$ has a unique right extension.
Two occurrences of $w$ now give a periodic right tail, contradicting
recurrence and unbounded complexity.

\section{Tameness of order preserving actions and generalized Helly theorem} \label{s:Order}
\sk

We use the notation of Definitions~\ref{c-ordMaps} and~\ref{d:COsystem}.
We give $M_+(X,Y)$ the pointwise topology and, for compact $X$,
$H_+(X)$ the compact-open topology. Here we drop the discreteness
assumption of the preceding coding discussion. Recall that LOP maps are
increasing in the non-strict sense and that the fibers of a COP map
must be circularly convex. By Proposition~\ref{inclusion},
$\mathrm{LODS}\subseteq\mathrm{CODS}$.

Every circularly ordered compact system is tame
(Theorem~\ref{t:CoisWRN}). The Sturmian cascade, the action of
$H_+([0,1])$ on $[0,1]$ and that of $H_+(\T)$ on $\T$ illustrate,
respectively, the three strict inclusions in Proposition~\ref{r:incl}.
Here the distinction between the two Helly theorems is useful.
Theorem~\ref{t:GenH} gives sequential selection for functions of bounded
variation. Theorem~\ref{t:lin-Helly} below gives first countability of
$M_+(X,Y)$ for compact metrizable LOTS $X,Y$. It is this last property
that yields tame$_{\mathbf 1}$ for linearly ordered compact metric
systems (Theorem~\ref{t:LOT1}). For the circle, $M_+(\T,\T)$ fails to
be first countable (Remark~\ref{r:c-Helly}).

\br
	\textbf{Orderable enveloping semigroups and the Tame$_\mathbf{2}$ class}
	\sk
\begin{lem}\label{l:separable-COTS}
	Every subspace of a separable COTS $X$ is separable.
	\end{lem}
	\begin{proof}
	For nonempty $X$ cut at $c\in X$ as in Proposition~\ref{cover}.
	A countable dense subset of $X\setminus\{c\}$, lifted to $X(c)$
	and augmented by $c^-,c^+$, is dense in $X(c)$. Such a subset exists
	since $X\setminus\{c\}$ is open in $X$. The separable LOTS $X(c)$
	is hereditarily separable \cite[Theorem~3.3]{LB}. For every $A\subseteq X$ the map
	$q_c$ sends the separable space $q_c^{-1}(A)$ continuously onto $A$.
	\end{proof}

\begin{thm}\label{t:EisCODS}
Let $(S,X)$ be a compact metrizable system. If $E(S,X)$ is circularly
orderable as a compact space, then $(S,X)$ is tame$_{\mathbf 2}$.
\end{thm}
\begin{proof}
By Lemma~\ref{l:Env-all}(5), $E(S,X)$ is separable. Apply
Lemma~\ref{l:separable-COTS} and Definition~\ref{d:Tame_k}.
\end{proof}
No compatibility of the order with multiplication is needed here.
Even without metrizability of $X$, circular orderability of $E(S,X)$
implies tameness of $(S,X)$. Indeed, $E(S,X)$ is then a WRN compactum
by Corollary~\ref{c:orderedGWRN} applied to the trivial group, and
Theorem~\ref{t:WRNE(X)} applies.

\begin{cor}\label{cor:St}
The classical Sturmian cascade $\Sp(\T,R_\alpha;\Z\alpha)$
of an irrational rotation is tame$_{\mathbf 2}$ and fails to be HNS.
\end{cor}
\begin{proof}
For the splitting construction see Lemma~\ref{c-doubling}.
By Remark~\ref{r:add}, the enveloping semigroup is circularly ordered
and contains Ellis' nonmetrizable double circle. Now apply
Theorems~\ref{t:EisCODS} and~\ref{t:GMUnew}(2)
(see also Theorem~\ref{t:GMU08} and
\cite[Theorems~1.1 and~1.2]{GMU08}).
\end{proof}

\sk
\begin{question}\label{q:c-ord}\openquestionindex{q:c-ord}{translation-invariant circular orders on Ellis semigroups beyond cascades}
For which c-ordered systems $(S,X)$ is $E(S,X)$ circularly orderable,
at least as a compact space \cite[Question~8.4]{GM-TC}? When can one
require the left translations by $S$, or even all left and right
translations of $E(S,X)$, to be COP?
\end{question}

A sufficient condition in the linear case is given in
\cite[Definition~5.3 and Theorem~5.4]{Me-C22}. Let $(G,K)$ be an
effective linearly ordered compact $G$-system. The action is
\emph{strongly monotone} with respect to a linear order on $G$ if
every orbit map $g\mapsto gx$, $x\in K$, is LOP. Then
\[
 p\leq q\quad\Longleftrightarrow\quad px\leq qx\quad(x\in K)
\]
defines a compatible linear order on $E(K)$ preserved by both left
and right translations. Indeed, this closed partial order is linear on
the dense set $j(G)$, hence on $E(K)$, and every $p\in E(K)$ is LOP.
The Ellis compactification $j\colon G\to E(K)$ is an order embedding.
It is also a topological embedding if $G$ carries the topology of
pointwise convergence on $K$ \cite[Remark~5.5]{Me-C22}. For separable
$G$, $E(K)$ is hereditarily separable and first countable.
Theorem~\ref{t:strongly-monotone-circular} below gives the circular
analogue asked for in \cite[Question~5.7]{Me-C22}. For cascades,
Theorem~\ref{t:circular-cascades} answers all parts of
Question~\ref{q:c-ord} affirmatively, even in the presence of isolated points.

Even for linearly ordered HNS systems the space $E(X)$ need not be
circularly orderable. Let $X$ be the ordered sum of two copies of
$[-\infty,+\infty]$. Let $\R^2$ act by independent translations on
the two copies, fixing the four endpoints. Evaluation at the two origins
identifies $E(X)$ with $[-\infty,+\infty]^2$. Indeed, as a translation
parameter tends to $\pm\infty$, the image of each finite point in that
copy tends to the corresponding endpoint.
Thus the system is HNS by Theorem~\ref{t:GMUnew}(1). The square remains
connected on deleting any two points, whereas deleting the first and
third points of an injective four-cycle in a COTS disconnects it.
The coordinatewise median on the square agrees with the pointwise median
on $E(X)$, since each evaluation is monotone in the corresponding parameter.

For the space version of Question~\ref{q:c-ord} one can use the
following criterion, as in Proposition~\ref{p:coding-order}. Put
$D=j(S)$ and $E=E(S,X)$. Then $E$ is circularly orderable iff $D$
admits a circular order $R$ such that the closures in $E^3$ of $R$
and its opposite meet only in triples with a repeated entry.
Necessity follows from Lemma~\ref{c-isclosed}. Conversely, by density,
each triple of distinct points belongs to exactly one of the two
closures. Its orientation is thus locally constant. Simultaneous
approximation by points of $D$ gives the circular order axioms.
The arcs are open in $E$, so compactness and
Proposition~\ref{Hausdorff} give the required topology.

\begin{thm}[Strongly monotone circular actions]\label{t:strongly-monotone-circular}
\AIproofmark[OpenAI Codex]
Let $(G,X)$ be an effective c-ordered compact $G$-system.
Suppose that $G$ admits a circular order $R$ for which every orbit map
$g\mapsto gx$ is COP. Then $R$ extends uniquely to a compatible circular
order on $E=E(G,X)$ for which all left and right translations are COP.
Thus $j\colon G\to E$ is an injective c-ordered semigroup compactification.
If $G$ is separable, $E$ is hereditarily separable and first countable.
If $X$ is metrizable, $(G,X)$ is tame$_{\mathbf 2}$.
\end{thm}
\begin{proof}
Identify $G$ with $j(G)$. By the preceding criterion it suffices first
to determine the orientation of triples $(u,v,w)\in G^3$ sufficiently
close to any given triple of distinct $p,q,r\in E$. If $px,qx,rx$ are
distinct for some $x$, their orientation does this by
Lemma~\ref{c-isclosed}. Otherwise, after relabeling, choose $x,y$ with
\[
 px\ne qx=rx,\qquad qy\ne py=ry.
\]
We may assume $Gx$ infinite. Indeed, if $Gx\cup Gy$ were finite, the
restrictions of elements of $E$ to this set would be rotations of a
finite cycle, so $qx=rx$ would imply $qy=ry$.

Choose $d\in G$ with $dx\notin\{px,rx\}$ and $dy\ne ry$. Indeed,
put $L=\{g:gy\ne ry\}$. If $L\ne G$, then $ry\in Gy$ and some $k$
moves $ry$, so $G=L\cup k^{-1}L$. Thus $Lx$ is infinite in either
case. Cut $G$ at $d$ as in Remark~\ref{r:chech}(2). Take convex open neighborhoods $U,V$
of $rx,ry$, respectively, with $px,dx\notin\ov U$ and
$qy,dy\notin\ov V$. The sets
\[
 \{g:gx\in U\},\qquad \{g:gy\in V\}
\]
are convex in the cut order, since they are circularly convex and
omit $d$ (Definition~\ref{c-ordMaps} and the observation following it).
For all sufficiently close triples the first contains $v,w$ and
omits $u$, while the second contains $u,w$ and omits $v$. Thus $w$
lies between $u$ and $v$. Since $dx,px,qx$ are distinct, we have
\[
 u<_d v\quad\Longleftrightarrow\quad [dx,ux,vx]
 \quad\Longleftrightarrow\quad [dx,px,qx].
\]
This determines the orientation and gives the unique extension.

The argument also determines $R$ on $G$ from the orbit maps alone.
Transporting $R$ by either translation of $G$ preserves the hypothesis,
since $(hg)x=h(gx)$ and $(gh)x=g(hx)$. Thus $R$ is bi-invariant.
The translations by elements of $G$ are homeomorphisms of $E$, so
they preserve the extended order by uniqueness. If a net $g_i\in G$
converges to $p\in E$, then $g_iq\to pq$ for every $q\in E$ by right
topologicity, and $gg_i\to gp$ for $g\in G$ by continuity of $g$ on $X$.
By \cite[Theorem~4.5]{Me-CircTop}, left translation by $p$ is COP on
$E$ and $g\mapsto gp$ is COP from $G$ to $E$. Its continuous extension
$q\mapsto qp$ is also COP. Indeed, approximate each finite
injective cycle in $E$ by cycles in $G$. Their images remain cycles
in the limit by the same theorem applied to $C_n$.

For separable $G$, $E$ is a separable COTS, hence hereditarily separable
by Lemma~\ref{l:separable-COTS}. For $|E|\geq3$, a countable
dense set together with the immediate neighbors of a given point,
when they exist, supplies the endpoints of a countable local base of
arcs at that point. The last assertion follows
from Theorem~\ref{t:EisCODS}.
\end{proof}

\br

	\textbf{Generalized Helly theorem and Tame$_\mathbf{1}$ class}
	\sk

Let $p\colon X\to Y$ be an increasing map of LOTS. If $X$ is first
countable and $Y$ is sequentially compact, $p$ has a one-sided limit
on each side from which $a\in X$ is approached
(see \cite[\S2, before Definition~2.1]{FontSanchis15}).
Indeed, the image of an increasing sequence approaching $a$ from
below converges to $\sup_{x<a}p(x)$, and similarly from above.
We put $p(a^-)=p(a)$ if $a\notin\overline{\{x:x<a\}}$, and
$p(a^+)=p(a)$ if $a\notin\overline{\{x:x>a\}}$.

\begin{lem}\label{l:propSIDE}
Let $p\colon X\to Y$ be LOP, where $X,Y$ are separable metrizable
LOTS and $Y$ is compact. Then
\ben
\item $p(a^-)\leq p(a)\leq p(a^+)$ for every $a\in X$.

\item $p$ is continuous at $a$ iff $p(a^-)=p(a^+)$.
\item $p$ has at most countably many discontinuities.
\een
\end{lem}
\begin{proof}
The first two assertions follow from monotonicity and the above
convention. For (3) take a countable base of open convex sets $B$
in $Y$. Each $p^{-1}(B)$ is convex, so at most two of its points
fail to be interior points. Every discontinuity of $p$ is such a
point for some $B$.
\end{proof}

\br
Call a point $u$ of a linearly ordered set $X$ \emph{singular}
if it has an immediate predecessor or an immediate successor.
Denote the set of these points by $\mathrm{sing}(X)$.

\begin{lem}\label{l:sing}
If $X$ is a compact metrizable LOTS, then $\mathrm{sing}(X)$ is at most
countable.
\end{lem}
\begin{proof}
For each jump $u<v$, that is, $(u,v)=\varnothing$, the initial ray
$\{x:x\leq u\}=\{x:x<v\}$ is clopen. Distinct jumps give distinct
rays. Every clopen subset of $X$ is a finite union of members of a
fixed countable base. Hence there are only countably many jumps, and
$\mathrm{sing}(X)$ consists of their endpoints.
Cf.~\cite[Lemma~4.8]{Me-CircTop}.
\end{proof}

The classical Helly space $M_+([0,1],[0,1])$ is first countable
\cite[Example~107, p.~127]{SteenSeebach78}. For compact metrizable
LOTS $X,Y$ see \cite[Theorem~8.7]{GM-TC} and
\cite[Theorem~4.11]{Me-CircTop}. For the domain, separability suffices.

\begin{thm}[Generalized Helly space]\label{t:lin-Helly}
Let $X$ be a separable LOTS and $Y$ a compact metrizable LOTS.
Then $M_+(X,Y)$ is compact and first countable in the pointwise topology.
\end{thm}
\begin{proof}
The order relation of $Y$ is closed, so $M_+(X,Y)$ is closed in
$Y^X$ and hence compact. Fix $p\in M_+(X,Y)$. By second countability
choose countably many open initial and final rays generating the
topology of $Y$. For each initial ray $U$ choose a countable cofinal
subset of $p^{-1}(U)$. Indeed, an initial segment with a last point
needs only that point, and otherwise its intersection with a countable
dense set is cofinal. Dually, for each final ray choose a countable
coinitial subset of its inverse image. Let $C$ be their union.

If $q\in M_+(X,Y)$ agrees with $p$ on $C$, then $p(x)\in U$ implies
$q(x)\in U$ for every chosen ray. For an initial ray take $c\in C$
with $x\leq c$ and $p(c)\in U$. Then $q(x)\leq q(c)=p(c)$. The case
of a final ray is similar. Thus $q=p$. Apply Proposition~\ref{countable}.
\end{proof}

Theorem~\ref{t:GenH} gives sequential compactness of
$BV_2([0,1],[0,1])$, yet no countable set determines the zero function
in this space. Indeed, it contains $\chi_{\{z\}}$ for every $0<z<1$.
By Lemma~\ref{l:BVprop} and Proposition~\ref{countable} this compact
space fails to be first countable at zero.

\sk
	\begin{thm} \label{t:LOT1}
		Every linearly ordered compact metric dynamical system is  tame$_\mathbf{1}$.
	\end{thm}
	\begin{proof}Let $X$ be a compact metrizable linearly ordered dynamical system.
		Every element $p \in E(X)$ is a LOP selfmap $X \to X$, because
		$M_+(X,X)$ is pointwise closed.
		So, $E$ is a subspace of $M_+(X,X)$ which is first countable by Theorem \ref{t:lin-Helly}.
	\end{proof}

	\begin{ex} \label{ex:Helly}
		Consider the natural action of $H_+([0,1])$ on $X=[0,1]$.
		By Theorem~\ref{t:LOT1} this system is tame$_{\mathbf{1}}$.
		Its enveloping semigroup is first countable but not hereditarily
		separable, so the system is not tame$_{\mathbf{2}}$.
		Indeed, for each $z\in(0,1)$ put
		\[
		f_z(x)=
		\begin{cases}
			0 & \text{if } x<z,\\
			\frac{1}{2} & \text{if } x=z,\\
			1 & \text{if } x>z.
		\end{cases}
		\]
		Let $h_z$ be the increasing piecewise linear homeomorphism with
		vertices $(0,0)$, $(z,1/2)$ and $(1,1)$. Then
		$x\mapsto h_z(x)^n/(h_z(x)^n+(1-h_z(x))^n)$ is an increasing
		homeomorphism converging pointwise to $f_z$. Thus $f_z\in E(X)$.
		The condition $1/4<p(z)<3/4$ isolates $f_z$ in the uncountable
		family $\{f_t:t\in(0,1)\}$.
	\end{ex}

	\br
		\textbf{Circularly ordered systems, in general, are not tame$_\mathbf{1}$}
		\sk

\begin{prop}\label{ex:T}
The natural action of the Polish group $H_+(\T)$ on $\T$ is minimal
and tame but fails to be tame$_{\mathbf 1}$.
\end{prop}
\begin{proof}
The action is transitive and is tame by Theorem~\ref{t:CoisWRN}.
Fix $a\in\T$. For each $b\ne a$ the enveloping semigroup contains the
loxodromic idempotent $p_{a,b}$ fixing $b$ and sending every other
point to $a$ (Figure~\ref{F2}). Indeed, identify each complementary
arc, ordered from $b$ towards $a$, with $\R$. Translation by $1$ in
both coordinates extends to an element of $H_+(\T)$ fixing $a,b$,
whose positive powers converge pointwise to $p_{a,b}$.

\begin{figure}[ht]
\centering
\scalebox{0.7}{\includegraphics{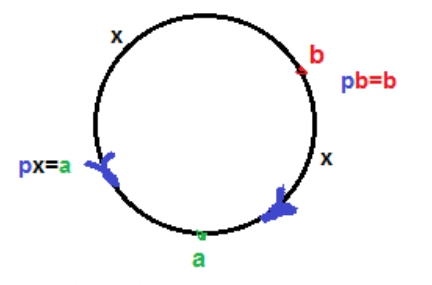}}
\caption{Loxodromic idempotent $p_{a,b}$}\label{F2}
\end{figure}

For distinct $b_n\ne a$ the maps $p_{a,b_n}$ converge pointwise to
the constant idempotent $p_a$. No countable $C\subseteq\T$ determines
$p_a$, since $p_{a,b}$ agrees with it on $C$ whenever $b\notin C\cup\{a\}$.
Apply Proposition~\ref{countable}
(cf.~\cite[Proposition~6.1(2)]{GM-TC}).
\end{proof}

This also gives a null system which fails to be tame$_{\mathbf 1}$.
Indeed, every group action on a regular continuum has zero topological
sequence entropy along every sequence \cite[Theorem~2.3]{GM-D}.

\sk
		\begin{remark} \label{r:c-Helly}
In fact, $E(H_+(\T),\T)=M_+(\T,\T)$. One inclusion follows from
pointwise closedness \cite[Theorem~4.5]{Me-CircTop}. Conversely, the
images under a COP map of a finite injective cycle form a cycle
(Definition~\ref{d:cycl}). Equal images form consecutive cyclic blocks,
even when there are only two distinct images. In disjoint small arcs
about the distinct images, replace each block by distinct points in
the prescribed cyclic order. The resulting finite correspondence
extends by interpolation on the intervening arcs to an element of
$H_+(\T)$. This proves pointwise density.
Thus the circular analogue of the Helly space is a separable
Rosenthal compactum by Proposition~\ref{ex:T} and
Theorems~\ref{D-BFT} and~\ref{tame-eq}, yet it is not first countable.
Neither Theorem~\ref{t:lin-Helly} nor Theorem~\ref{t:LOT1} extends
to circular orders in general.
\end{remark}

\begin{exer}\label{ex:interval-E}
For $I=[0,1]$ show that
\[
E(H_+(I),I)=\{p\in M_+(I,I):p(0)=0,\ p(1)=1\}.
\]
Compare Example~\ref{ex:Helly} and Remark~\ref{r:c-Helly}.
\end{exer}
		\begin{remark} \label{r:int}
For $G=\Aut(\Q_\circ)$ with the topology of pointwise convergence on
the discrete rational circle $\Q_\circ=\Q/\Z$, recall from
Corollary~\ref{c:Aut} that $M(G)\cong\Sp(\T;\Q_\circ)$
(see \cite[Theorem~5.2(3), arXiv version]{GM-UltraHom19} and
Remark~\ref{R:Factors}). The lifted action is jointly continuous.
Indeed, the clopen arcs $(u^-,v^+)$, $u\ne v$ in $\Q_\circ$, form a
base and each is preserved by the open subgroup fixing $u$ and $v$.
This compact metrizable $G$-system is tame by Theorem~\ref{t:CoisWRN}.
To see that it fails to be tame$_{\mathbf 1}$, take $a,b$ irrational
in the proof of Proposition~\ref{ex:T}. On each arc choose the
identification with $\R$ to carry the rational points onto $\Q$,
by extending an order isomorphism of the two countable dense orders.
Translation by $1$ then preserves the rationals. Its lift to the split
circle belongs to the action of $G$. Since $a,b$ are unsplit, its
positive powers again converge to $p_{a,b}$, now on $M(G)$.
Varying $b$ among the irrational points gives the same argument at $p_a$.
\end{remark}

\sk
\subsection{Tameness and Rosenthal representations of circularly ordered systems}\label{Sec-Ros}

Consider first a compact c-ordered $S$-system $K$. By
\cite[Theorem~4.5]{Me-CircTop}, $M_+(K,K)$ is pointwise closed in $K^K$.
Since it contains all translations, it contains $E(K)$. Each $p\in E(K)$
is therefore COP and hence fragmented by Theorem~\ref{monot}. The Ellis
criterion (Theorem~\ref{t:EnvTame}) gives tameness. We now obtain a
representation on a single Rosenthal space, even when $K$ is nonmetrizable.

\begin{thm}\label{t:CoisWRN}
Every c-ordered compact $S$-system $K$ is tame and weakly Rosenthal
representable. For jointly continuous actions we have
$\mathrm{CODS}\subseteq\mathrm{WRN}\subseteq\mathrm{Tame}$
\cite[Theorem~4.5]{GM-CircOrd18}. If $K$ is metrizable, the representing
space can be chosen separable.
\end{thm}
\begin{proof}
Consider all continuous $f\colon K\to[0,1]$ with
$\Upsilon_{\mathrm{circ}}(f)\leq 2$. This family is tame by
Theorem~\ref{newprinciple} and $S$-invariant by the observation after
Definition~\ref{d:BVord}. Indeed, under a COP map a cycle may acquire
repetitions, which do not affect the variation sum. By
Theorem~\ref{t:WRN}(1) it suffices to separate points
(cf.~\cite[Theorem~3.8]{GM-CircOrd18}).

For $|K|\leq2$ all $[0,1]$-valued functions on $K$ belong to the family.
Otherwise, given distinct $a,b\in K$, cut at a third point $c$. On the
compact LOTS $K(c)=[c^-,c^+]$ assume, after interchanging $a,b$ if necessary,
that $c^-<a<b<c^+$. On any compact linearly ordered interval, its distinct
endpoints can be separated by a continuous increasing map to $[0,1]$ taking
the endpoint values $0,1$ \cite[Lemma~2.7]{Me-CircTop}. On $[c^-,a]$ take
the constant zero function, on $[a,b]$ take such an increasing function, and
on $[b,c^+]$ take one minus such a function. They agree at the junctions and
define a continuous $u\colon K(c)\to[0,1]$ of linear variation at most $2$.
Since $u(c^-)=u(c^+)$, the quotient map gives a continuous $f_0\colon K\to[0,1]$
with $u=f_0\circ q_c$. Now $f_0(a)=0$, $f_0(b)=1$ and
$\Upsilon_{\mathrm{circ}}(f_0)=\Upsilon_{\mathrm{lin}}(u)\leq2$
by Lemma~\ref{r:FinCol}. Finally, for metrizable $K$ apply
Theorem~\ref{t:general}(b).
\end{proof}

\begin{cor}\label{c:orderedGWRN}
Every generalized circularly or linearly ordered $G$-space with a continuous
order-preserving action of a topological group admits a Rosenthal representation
which is a topological embedding on the phase space.
\end{cor}
\begin{proof}
Embed the $G$-space into a compact ordered $G$-space by
Theorem~\ref{t:NovakUniformityInternal}. In the linear case use also
Proposition~\ref{inclusion}. A representation of the compact system given
by Theorem~\ref{t:CoisWRN} restricts to the required representation.
See \cite[Section~13]{Me-CircTop}.
\end{proof}
For the trivial group this gives the corresponding topological assertion.
The double arrow space, for instance, is WRN and fails to be RN
\cite[Example~5.9]{Nam}.

\subsection{Representations of topological groups on Rosenthal spaces}\label{s:TopGr}

\begin{thm}\label{t:GrRepr} \cite[Theorem~13.5]{Me-CircTop}
For every compact COTS $K$, the group $H_+(K)$ with the compact-open topology
is Rosenthal representable. In particular, this holds for $H_+(\T)$.
\end{thm}
\begin{proof}
Put $G=H_+(K)$. Represent the natural $G$-space $K$ on a Rosenthal space $V$
by Theorem~\ref{t:CoisWRN}. Write $h\colon G\to\Is(V)$ for the continuous
co-homomorphism and $\alpha\colon K\hookrightarrow B_{V^*}$ for the equivariant
weak-star embedding. With $vg=h(g)v$ we have
$\langle vg,\psi\rangle=\langle v,g\psi\rangle$ and
$h(g)^*\alpha(x)=\alpha(gx)$. Thus $j(g)=h(g^{-1})$ is a continuous
homomorphism, injective by faithfulness of the action on $K$.

Suppose $j(g_i)\to j(g)$ strongly. For each $v\in V$,
\[
\sup_{x\in K}|\langle v,\alpha(g_i^{-1}x)-\alpha(g^{-1}x)\rangle|
\leq\|j(g_i)v-j(g)v\|\longrightarrow0.
\]
Since $\alpha$ embeds the compact space $K$ into the weak-star ball,
$g_i^{-1}\to g^{-1}$ uniformly on $K$. Continuity of inversion gives
$g_i\to g$ in $G$, so $j$ is a topological group embedding.
\end{proof}

\begin{defin}\label{d:pseudolinear}
A topological group is \emph{c-orderly} if it is a topological subgroup of
$H_+(K)$ for some compact COTS $K$.
\end{defin}
Thus every c-orderly group $G$ is Rosenthal representable. Moreover,
for $G\leq H_+(K)$ with the induced topology the Ellis compactification
$G\to E(G,K)$ is a topological embedding by
\cite[Corollary~7.10]{Me-CircTop}. By Theorem~\ref{t:CoisWRN} and
Lemma~\ref{l:both}(2), $E(G,K)$ is tame both as a $G$-system and as a
semigroup. Pulling back its continuous real functions, we see that
$\Tame(G)$ separates points and closed subsets of $G$. In particular,
this answers Question~\ref{q:smallSC}(b) for $H_+(\T)$
(cf.~\cite[Remark~4.14]{GM-survey14}).

\begin{remark}\label{r:reversing}
If $H$ has finite index in $G$, take a finite set $D$ of left coset
representatives. For a compact $G$-space $K$ one has $E(G,K)=D E(H,K)$.
Theorem~\ref{t:EnvTame} then shows that $(G,K)$ is tame if and only if
$(H,K)$ is tame. In particular the full homeomorphism group of the circle
acts tamely on $\T$. Its enveloping semigroup contains
$E(H_+(\T),\T)$, so the action fails to be tame$_{\mathbf 1}$ by
Proposition~\ref{ex:T}.
\end{remark}

\subsection{Some Sturmian like symbolic $\Z^k$-systems are c-ordered}\label{s:m}

For background on multidimensional Sturmian sequences and substitutions
see V.~Berth\'e, S.~Ferenczi and L.Q.~Zamboni~\cite{BFZ} and
T.~Fernique~\cite{Fernique}.
To realize a coding by half-open arcs as a continuous function we split the
endpoints of the arcs and their translates.

\begin{lem}\label{c-doubling} \cite[Lemmas~6.2 and~6.5]{Me-CircTop}
Let $X$ be a compact COTS and $A\subseteq X$. Replacing each $a\in A$ by
two consecutive points $a^-,a^+$ gives a compact COTS
$X_A=\Sp(X;A)$ and a continuous onto COP map $\nu\colon X_A\to X$.
If $X$ is metrizable and $A$ is countable, $X_A$ is metrizable.
An action of a discrete group $G$ by COP homeomorphisms preserving $A$
lifts to a continuous action on $X_A$ for which $\nu$ is equivariant.
\end{lem}
Indeed, take the circular lexicographic product
$X\otimes_c\{-,+\}$, with $-<+$, replacing each point by a consecutive
pair in the given circular order \cite[Definition~5.2]{Me-CircTop}.
Give $(X\times\{-\})\cup(A\times\{+\})$ the interval topology of its
induced order. The projection $\nu$ forgets the second coordinate, and
the lift sends $a^\pm$ to $(ga)^\pm$. The topological assertions follow
from the cited lemmas. As in \cite[Lemma~2.11]{GM-CircOrd18}, the
lifts of points tending strictly to $a$ from the negative or positive
side tend to $a^-$ or $a^+$, respectively. For $A=\varnothing$ the
projection is the identity.

\begin{defin}\label{d:ColFun}
Let $c_0,\ldots,c_d$ be an injective cycle in a c-ordered set $X$
(Definition~\ref{d:cycl}), $d\geq1$, and put $c_{d+1}=c_0$.
A \emph{coloring function} for the partition $X=\bigcup_{i=0}^d[c_i,c_{i+1})$
is a map $f\colon X\to\Delta=\{0,\ldots,d\}$ constant on each arc.
It is \emph{proper} if different arcs have different colors.
The standard coloring assigns the value $i$ to $[c_i,c_{i+1})$.
\end{defin}
The standard coloring is COP onto $C_{d+1}$. A permutation of the
colors preserves properness but may change their circular order.

\begin{defin}\label{d:ColFunT}
Let $G=\Z^k$, $k\geq1$, act on $\T$ by $gt=t+h(g)$, where
$h(n_1,\ldots,n_k)=\sum_{j=1}^k n_j\alpha_j$ and at least one angle is
irrational. For a proper coloring $f$ of a finite cyclic partition of $\T$
and $z\in\T$, the coding $\varphi=m(f,z)$ is the multidimensional
\emph{$(k,d)$-Sturmian like sequence} $\varphi(g)=f(z+h(g))$.
\end{defin}

Tameness of the coding and of its subshift follows already from
Theorem~\ref{t:tame-typeOften}(3),(4), even for a coloring which is
not proper. For a proper coloring we can identify the system explicitly.

\begin{thm}\label{t:multi} \cite[Theorem~5.3]{GM-CircOrd18}
Let $A$ be the union of the $G$-orbits of the partition endpoints. The subshift
$G_\varphi=\cls_p(G\varphi)\subseteq\Delta^G$ is isomorphic to the compact
metrizable minimal c-ordered $G$-system $\T_A$. In particular $G_\varphi$ is
tame and $\varphi\in\Tame(G)$.
\end{thm}
\begin{proof}
The set $A$ is countable. Every nonempty open set of $\T_A$ contains the
whole preimage of a nonempty open arc of $\T$. This follows from the
one-sided interval neighborhoods of the split points and the usual arc
neighborhoods elsewhere. Since $h(G)$ is dense, every orbit in $\T_A$ is dense.

The arcs $[c_i^+,c_{i+1}^+)=(c_i^-,c_{i+1}^+)$ are clopen and partition
$\T_A$. Giving each its original color defines a continuous
$f^+\colon\T_A\to\Delta$. The map
\[
  \Phi\colon\T_A\longrightarrow\Delta^G,\qquad
  \Phi(x)(g)=f^+(gx),
\]
is continuous and equivariant for the shift of Definition~\ref{d:tametype1},
since $\Phi(sx)(t)=f^+((ts)x)=\Phi(x)(ts)$.
It sends the lift $z^+$ (or the unique lift if $z\notin A$) to $\varphi$,
so its image is $G_\varphi$.

To see injectivity, first take the two points over $a\in A$. Some $g\in G$
carries $a$ to an endpoint $c_i$. Its lifts are carried to $c_i^-,c_i^+$,
which have the two different colors of the adjacent arcs. Now consider
distinct base points $u,v$. The rotation by $v-u\ne0$ cannot preserve a
proper open arc of the partition. Hence there is a nonempty open set of
translations putting $u$ in the interior of that arc and $v$ in the interior
of a different arc (discard the finitely many endpoints). Choose such a
translation in $h(G)$. Its coordinate distinguishes any two lifts of $u,v$.
Thus $\Phi$ is a homeomorphism onto $G_\varphi$. Theorem~\ref{t:CoisWRN}
gives tameness, and evaluation at the identity realizes $\varphi$ as a
function coming from this tame system.
\end{proof}

By Theorem~\ref{t:matTame}, $\varphi(g)=\langle vg,\psi\rangle
=\langle v,g\psi\rangle$ for an isometric co-representation on a
Rosenthal space $V$. Passing to the closed linear span of $vG$, we may
take $V$ separable (cf.~Remarks~\ref{r:codes}(2)).

\begin{remark}\label{r:add}
For the classical Sturmian coding of the irrational rotation $R_\alpha$
the endpoints $0,1-\alpha$ lie in a single orbit. Thus $A=\Z\alpha$ and
the subshift is $\Sp(\T,R_\alpha;A)$. Its enveloping semigroup consists
of the isolated powers of the shift and Ellis' double circle
$\T_{\T}=\T\otimes_c\{-,+\}$ \cite[Example~14.10]{GM-hns06}.

More generally, let $H$ be a dense subgroup of $\T$, acting as a
discrete group by rotations, and let $A\subseteq\T$ be nonempty and
$H$-invariant. Denote the lifted rotations
on $\T_A$ by $R_h$, $h\in H$. For $\theta\in\T$ put
\[
 P_\theta^\pm(x)=(\nu(x)+\theta)^\pm,\qquad x\in\T_A,
\]
where $t^-=t^+$ denotes the unique lift if $t\notin A$. Then
\[
 E(H,\T_A)=\{P_\theta^-,P_\theta^+:\theta\in\T\}
             \cup\{R_h:h\in H\}.
\]
In the circular lexicographic order insert $R_h$ between $P_h^-$ and
$P_h^+$ for each $h\in H$ (cf.~\cite[\S6.1]{GM-CircOrd18}).

Indeed, the resulting ordered space is compact, since it is obtained
from $\T\otimes_c\{-,0,+\}$ by omitting isolated middle points.
Approaching $\theta$ strictly from either side gives, at every $x$,
the corresponding one-sided limit $(\nu(x)+\theta)^\pm$. Thus all
evaluations are continuous, and the $R_h$ form a dense set of isolated
points. Different angles are distinguished by projection. The two
signs are distinguished by choosing $\nu(x)+\theta\in A$, and $R_h$
preserves the two lifts over a point of $A$ whereas $P_h^\pm$ identify
them. This gives the asserted homeomorphism with the pointwise closure.

The double circle contains a closed arc which is a compact LOTS with
uncountably many jumps, hence is nonmetrizable by Lemma~\ref{l:sing}.
Thus all the systems of Theorem~\ref{t:multi}, with $H=h(G)$, are
tame$_{\mathbf 2}$ and fail to be HNS by Theorems~\ref{t:EisCODS}
and~\ref{t:GMUnew}(2). If $A=\varnothing$, the enveloping semigroup
of the unsplit rotation action is just $\T$.

For the classification of circularly ordered topologically transitive
cascades without isolated points as split irrational rotations see
\cite[Theorem~6.1]{GM-CircOrd18}. For the role of isolated points see
the example following Proposition~\ref{p:coding-order}.
\end{remark}

\begin{thm}[Circularly ordered cascades]\label{t:circular-cascades}
\AIproofmark[OpenAI Codex]
For every c-ordered compact cascade $(X,T)$ the enveloping semigroup
$E=E(X,T)$ admits a compatible circular order for which all left and
right translations are COP. In particular, $(E,\widehat T)$, where
$\widehat T(p)=Tp$, is a c-ordered cascade. If $X$ is metrizable,
$(X,T)$ is tame$_{\mathbf 2}$.
\end{thm}

For cascades this answers Question~8.4 of Glasner and the author
\cite{GM-TC} and all parts of Question~\ref{q:c-ord}, including the
one about translations by arbitrary elements of $E$.
For Sturmian like cascades see \cite[Corollary~13.12]{Me-CircTop}.

\begin{proof}
It suffices to order $E$ as a cascade. Indeed, if $T^{n_i}\to p$ in
$E$, then $\widehat T^{n_i}(q)\to pq$ for every $q\in E$ by right
topologicity. Thus $\lambda_p$ is COP by
\cite[Theorem~4.5]{Me-CircTop}. The continuous right translation
$\rho_p\colon q\mapsto qp$ agrees with $\lambda_p$ on the dense set of powers of $T$,
since each power commutes with $p$. Hence $\rho_p$ is also COP.
As in Theorem~\ref{t:strongly-monotone-circular}, approximate each
finite injective cycle by cycles of powers and apply the same closedness
theorem to their images. This takes care of convexity of the fibers as well.

\smallskip
\nt\emph{Suppose that $a$ has least period $k$.}
Put $F=T^k$. If $F=\mathrm{id}$, use the usual circular order of the
finite cyclic group. Otherwise $F$ lifts to an increasing homeomorphism
of the compact LOTS $X(a)=[a^-,a^+]$ (Proposition~\ref{cover}).
Its orbits are monotone, so $p_\pm=\lim_{n\to\pm\infty}F^n$ exist
pointwise on $X$. The powers are distinct since a nonconstant orbit
in the cut is strictly monotone. Neither limit is a power since
$Fp_\pm=p_\pm$. Thus $E_F=E(X,F)$ is the two-ended compactification
of $\Z$, with the ends identified if $p_-=p_+$. Indeed, the extension
of $n\mapsto F^n$ from the two-ended compactification onto $E_F$ is
continuous and makes no other identifications.

If $p_-\ne p_+$, give $E_F$ the order
$p_-<\cdots<F^{-1}<e<F<\cdots<p_+$. The copies $T^iE_F$,
$0\leq i<k$, cover $E$ and are clopen, being distinguished by
evaluation at $a$. Take the circular order of their ordered sum
(Proposition~\ref{inclusion}). Multiplication by $T$ carries each
block to the next, preserving the order within the blocks. On passing
from the last to the first it acts in these coordinates by $q\mapsto Fq$,
which shifts the powers and fixes both ends.

If $p_-=p_+$, then $a$ is the only fixed point of $F$. Indeed, another
fixed point $b$ would lie strictly between $a^-$ and $a^+$. A nonconstant
orbit in the cut would stay on one side of $b$. Its two limits are
distinct by strict monotonicity and cannot be the pair $a^-,a^+$.
They remain distinct in $X$, a contradiction. Since $Ta$ is fixed by
$F$, we have $k=1$. On the one-point compactification
$E=\{T^n:n\in\Z\}\cup\{p_\infty\}$, where $p_\infty=p_-=p_+$, use
$[p_\infty,T^m,T^n]$ iff $m<n$. The shift preserves this order and
the arcs about $p_\infty$ have finite interval complements in $\Z$.

\smallskip
\nt\emph{Suppose that $T$ has no periodic points.}
There is no nonempty proper clopen invariant subset $A$ of $X$.
Indeed, cut at a point outside $A$. By compactness $A$ is covered by
finitely many open intervals contained in $A$. Thus it has only finitely
many maximal convex pieces, each clopen in $A$ and hence compact.
These are precisely its maximal circularly convex subsets, so $T$
permutes them. Some positive power preserves a piece and is increasing
there, since the arc between two points in their linear order stays
in the piece. It fixes the least point, a contradiction.

We may assume $X\ne\emptyset$. For distinct $i,j,k\in\Z$ the set
$\{x:[T^ix,T^jx,T^kx]\}$ is
invariant and clopen by Lemma~\ref{c-isclosed}, since the opposite
orientation describes its complement. Thus the orientation is
independent of $x$. Give $\Z$ the circular order induced by any one
orbit. All orbit maps are then injective and COP. Apply
Theorem~\ref{t:strongly-monotone-circular}. The assertion for
metrizable $X$ follows in both cases from Theorem~\ref{t:EisCODS}.
\end{proof}

\begin{exer}\label{ex:double-circle-product}
In Remark~\ref{r:add} suppose $A\ne\varnothing$. Show that
\[
P_\theta^\varepsilon P_\phi^\delta=P_{\theta+\phi}^\varepsilon,\qquad
R_hP_\theta^\varepsilon=P_\theta^\varepsilon R_h=P_{\theta+h}^\varepsilon
\quad(\varepsilon,\delta\in\{-,+\}).
\]
Find all idempotents and the topological center of $E(H,\T_A)$.
Deduce that this semigroup is noncommutative although $H$ is abelian.
\end{exer}

\filbreak
\section*{Notes to Chapter~\thechapter}

A.~K\"ohler \cite{Ko} studied the effect of passing from a single
transformation to the induced transformation on probability measures.
For metrizable group systems E.~Glasner \cite{Gl-tame} proved that
this passage preserves the enveloping semigroup of a tame system.
See Theorem~\ref{t:tame is inj} for the general case.

An early application of Banach space methods in dynamics is due
to E.~Glasner and B.~Weiss \cite[Theorem~A and \S2]{GW-95}. Using the
local theory of Banach spaces they proved that if a compact metric
cascade $(X,T)$ has zero topological entropy, so does $(P(X),T_*)$.
Their interpolating sets of positive density in symbolic supports
\cite[Theorem~3.1]{GW-95} are independence sets for the corresponding
one-coordinate cylinders. See also D.~Kerr and H.~Li \cite[\S\S2, 6]{KL}.

In our joint work with E.~Glasner \cite{GM-hns06,GM-rose12} we obtained
the dynamical Bourgain--Fremlin--Talagrand dichotomy and developed the
representation theory of tame systems on Rosenthal Banach spaces.
The results of S.~Todor{\accent20 c}evi\'c and R.~Pol on separable
Rosenthal compacta led us to distinguish several classes of tame
systems \cite{GM-TC}. The projective and spherical actions studied by
R.~Ellis \cite{Ellis-93} and E.~Akin \cite{Ak-98} illustrate how first
countability of the enveloping semigroup can be lost under factors
(Remark~\ref{r:tri}).

Extending his earlier work for abelian groups \cite{Gl-str}, E.~Glasner
\cite[Theorem~5.3 and Corollary~5.4]{Gl-StrTame}
proved the following structure theorem. For every minimal metrizable
tame $G$-system $X$, with $G$ an arbitrary group, there is a
commutative diagram
\[
\xymatrix@C=3.5em@R=1.6em{
  & \widetilde X \ar[dl]_{\eta} \ar[dd]_{\pi}
  & X^* \ar[l]_{\theta^*} \ar[d]^{\iota} \ar@/^2.5pc/[dd]^{\pi^*} \\
X & & Z \ar[d]^{\sigma} \\
  & Y & Y^* \ar[l]^{\theta}
}
\]
Here $\widetilde X$ is again minimal, metrizable and tame.
The extension $\eta$ and the system $Y$ are strongly proximal.
The point distal extension $\pi$ admits a unique relatively invariant
measure, i.e., a continuous $G$-map $y\mapsto\nu_y\in P(\widetilde X)$
with $\nu_y(\pi^{-1}(y))=1$. The maps $\theta,\theta^*,\iota$ are
almost one-to-one and $\sigma$ is isometric, with $\pi^*=\sigma\circ\iota$.

If $X$ admits an invariant probability measure $\mu$ (in particular,
if $G$ is amenable), then $X$ is almost automorphic. In this case
$Y$ is a singleton and $X=\widetilde X$ is an almost one-to-one
extension of an equicontinuous system $Z$. Moreover, $\mu$ is unique
and the factor map $X\to Z$ is a measure theoretical isomorphism
for $\mu$ and the Haar measure on $Z$.

For the Sturmian system the factor map onto the irrational rotation
is one-to-one off a single orbit, a countable set of Haar measure zero.
The enveloping semigroup of the Sturmian system contains Ellis' double
circle (Remark~\ref{r:add}). See also our work with E.~Glasner on
symbolic codings \cite{GM-MoreTame18,GM-CircOrd18}.

For the connection between our work with E.~Glasner on subsets of
$\Z$ and M.~Komisarchik's criteria for Asplund and tame functionals
\cite{Kom-Arens26} see \S\ref{s:tame-functionals}.

\chapter{Topological median algebras}
\label{s:MedianAlg}

The interval, the square and a dendron have a common feature. Each
carries a natural continuous median. On an interval both increasing
and decreasing maps preserve the median. On a dendron every
homeomorphism preserves it. On the square, with its coordinatewise
median, the two coordinate functions are independent. Recall that
already an independent \emph{pair} of monotone real functions is
impossible on a median pretree (Theorem~\ref{p:ConvFun}).

We consider two problems. Given an action of a topological group $G$
by median automorphisms on $X$, find a compactification on which both
the median and the action extend continuously. When can the resulting
compact $G$-system be represented on a Rosenthal Banach space?
The answer to the first question involves the retractions onto
\emph{chain intervals}. The second question leads to the rank of $X$
and to the independence of halfspaces.

We also consider median-preserving maps without assuming continuity.
In particular, if every interval of a topological median algebra $X$
has subinfinite rank, then every such map into a median algebra
with its intrinsic uniformity is fragmented. This applies to all
elements of the enveloping semigroup of a compact median system
under the same rank assumption.

Our main references are \cite{GM-D,Me-PretrBV,Me-TameMedian,Me-MedIntr}.
We use the results of Sections~\ref{s:CircLinOrd} and~\ref{s:orderedBV}.
In Section~\ref{s:med-Sarnak} we give applications to Sarnak's
conjecture and to operators on Rosenthal spaces.

\section{Rank and independence}\label{s:med-rank}

Recall the median identities and the definition of convexity preceding
Remark~\ref{r:med}. We write $m(x,y,z)$ for the median and
$[x,y]=\{z:m(x,z,y)=z\}$. A \emph{median morphism} (MM, for short)
\index[t]{median morphism}
is a median-preserving map $f\colon X\to Y$. Equivalently,
$f([x,y])\subseteq [f(x),f(y)]$ for every $x,y\in X$, or the inverse
image of every convex set is convex. We use the notation $M(X,Y)$
of Definition~\ref{d:monot2} also for median algebras.
For topological median algebras let $M_c(X,Y)$ denote the continuous
members of $M(X,Y)$.

\begin{defin}\label{d:med-wall}
A \emph{wall} of a median algebra $X$ is a partition
$\{H,H^c\}$ of $X$ into two nonempty convex sets, called
\emph{halfspaces}.\index[t]{halfspace}
Two walls \emph{cross} if each side of the first meets each side
of the second. Denote by $\mathcal H(X)$ the family of halfspaces.
Thus the nonconstant members of $M(X,\{0,1\})$ are precisely the
functions $\chi_H$, $H\in\mathcal H(X)$.

The \emph{rank} of $X$\index[t]{rank of a median algebra}
is the supremum of the integers $n\ge 0$ such that the median cube
$\{0,1\}^n$ embeds as a median subalgebra of $X$. We say that $X$ has
\emph{subinfinite rank} if every family of pairwise crossing walls
is finite \cite[p.~116]{Bow-Med}.
\end{defin}

We recall some basic facts on median algebras. See
\cite[Lemmas~7.1.1, 8.1.3 and 8.2.1]{Bow-Med} and
\cite[Fact~2.2]{Me-TameMedian}.
\begin{fact}\label{f:med-walls} \
\ben
\item Disjoint nonempty convex sets can be separated by a wall.
Every wall of a median subalgebra is induced by a wall of $X$.
\item Every finite family of pairwise intersecting nonempty convex
sets has nonempty intersection.
\item The rank of $X$ is the supremum of the sizes of finite families
of pairwise crossing walls.
\een
\end{fact}

In particular, halfspaces separate points. We can therefore check
median identities in the two-element algebra, using the embedding
\[
 X\longrightarrow\{0,1\}^{\mathcal H(X)},\qquad
 x\longmapsto(\chi_H(x))_{H\in\mathcal H(X)}.
\]
For example, intervals are convex and
$\phi_{a,b}(x):=m(a,x,b)$ is a median retraction onto $[a,b]$,
called the \emph{gate}.\index[t]{gate retraction}
In each coordinate it is either constant or the identity. Also,
finitely generated median algebras are finite. Indeed, on $k$
generators each median term induces one of the finitely many
functions $\{0,1\}^k\to\{0,1\}$.

A product of $n$ nontrivial chains has rank $n$. Indeed, it contains
an $n$-cube. Conversely, each nonconstant chain coordinate on an
embedded finite cube can distinguish edges in only one direction.
Its cuts are nested, and each nontrivial cut is a coordinate halfspace
of the cube. To see the latter, take an edge cut by the wall. The
gate onto this edge has the two sides as fibers, by convexity.
Thus at least as many coordinates as directions are needed.

\begin{thm}\label{t:med-ind}\cite[Theorem~3.2 and Remark~3.4]{Me-TameMedian}
The supremum of the sizes of finite independent families in
$M(X,[0,1])$ is the rank of $X$. Moreover,
$M(X,[0,1])$ is tame if and only if $X$ has subinfinite rank.
\end{thm}
\begin{proof}
For pairwise crossing walls, choose one side of each of finitely many
of them. By Fact~\ref{f:med-walls}(2) the chosen sides have a common
point. Thus the corresponding characteristic functions are independent.
Conversely, let $f_i$ be independent with thresholds $s<t$.
For $s<c<t$ the sets
\[
 H_i=\{x:f_i(x)<c\},\qquad H_i^c=\{x:f_i(x)\ge c\}
\]
are convex and realize every finite pattern. In particular the walls
cross pairwise. Apply Fact~\ref{f:med-walls}(3).
\end{proof}

For instance, take the median subalgebra of
$\prod_{n\ge1}\{0,1\}^n$ consisting of the points with at most one
nonzero block. A halfspace missing the origin is contained in one
block, since the interval between points in different blocks contains
the origin. Two such halfspaces from different blocks are disjoint.
Thus every family of pairwise crossing walls is supported on a single
finite cube. This algebra has subinfinite rank and contains cubes of
arbitrarily large finite dimension \cite[Example~3.5]{Me-TameMedian}.

\begin{cor}[Helly's selection principle]\label{c:med-helly}
Let $X$ have subinfinite rank. Every uniformly bounded sequence of
real median morphisms on $X$ admits a pointwise convergent subsequence
whose limit is a median morphism. More generally, $M(X,K)$ is
sequentially compact in the pointwise topology if $K$ is a compact
metrizable topological median algebra and $M_c(K,[0,1])$ separates
points.
\end{cor}
\begin{proof}
After rescaling, apply Theorem~\ref{t:med-ind} and
Corollary~\ref{c:tame-selection}. In the second case countably many
members of $M_c(K,[0,1])$ suffice to separate points, since $K^2$
off the diagonal is Lindel\"of. They embed $K$ as a closed subspace
of the countable cube. Use the first assertion and diagonal selection
in these coordinates. The median identity passes to the limit.
See \cite[Theorem~4.1 and Corollary~4.3]{Me-TameMedian}.
\end{proof}

Compare Theorem~\ref{t:GenHelly}(2), where the rank is arbitrary
and a common bound on the variation is assumed. The example on the
square preceding that theorem shows why the two selection principles
are useful even for rank two.

\section{The intrinsic uniformity}\label{s:med-intrinsic}

A \emph{topological median algebra}\index[t]{topological median algebra}
is a Hausdorff space $X$ with a continuous median $m\colon X^3\to X$.
In particular, all gates are continuous. We will also consider the
intrinsic topology of an abstract median algebra, which need not be
Hausdorff.

Order the interval $[a,b]$ from $a$ by $x\le_a y$ if $x\in[a,y]$.
In halfspace coordinates, reversing the coordinates if necessary
so that $a$ is zero, this is the coordinatewise order. The interval
is a distributive lattice with
\[
 x\wedge y=m(a,x,y),\qquad x\vee y=m(b,x,y).
\]
We call $[a,b]$ a \emph{chain interval} if this order is linear.
Every interval of a median pretree is a chain interval. In a square
one must distinguish a side from the interval between opposite vertices.

\begin{defin}\label{d:med-intrinsic}\cite{Me-MedIntr}
On a linearly ordered set $L$ use the interval uniformity, with
uniform subbase consisting of the covers
\[
 \{(-\infty,d),(c,\infty)\},\qquad c<d,\quad c,d\in L.
\]
It induces the order topology and its completion is the Dedekind
compactification \cite[Fact~3.1, Lemma~3.2 and Proposition~4.4]{Me-MedIntr}.
The \emph{intrinsic median uniformity} $\mathcal U_m$ on $X$
\index[t]{intrinsic median uniformity}
is the initial uniformity of all the gates $\phi_{u,v}$ onto
nontrivial chain intervals with their interval uniformities.
Denote its topology by $\tau_m$. We write $X\in(T_2^m)$ when these
gates separate points.
\end{defin}

\begin{prop}\label{p:med-branch}
For $u\ne v$ put $S_v^u=\{x:m(u,x,v)=v\}$ and $B_v^u=X\setminus S_v^u$.
\ben
\item The covers $\mathcal B_{u,v}=\{B_v^u,B_u^v\}$, where $[u,v]$
is a chain interval, form a uniform subbase of $\mathcal U_m$.
Their members are convex and form an open subbase of $\tau_m$.
\item The uniformity $\mathcal U_m$ is precompact and the median
is uniformly continuous. It is Hausdorff precisely for $X\in(T_2^m)$.
\item If $\sigma$ is a Hausdorff topology making the median continuous,
then $\tau_m\subseteq\sigma$. Equality holds if $\sigma$ is compact
and $X\in(T_2^m)$.
\een
\end{prop}
\begin{proof}
For $u\le_u c<_u d\le_u v$ we have
$\phi_{c,d}\phi_{u,v}=\phi_{c,d}$, as is seen in halfspace
coordinates. On $[u,v]$ the gate onto $[c,d]$ is just truncation
at $c,d$. Hence the inverse images of $[u,d)$ and $(c,v]$ under
$\phi_{u,v}$ are $B_d^c$ and $B_c^d$, respectively. Conversely take
$c=u,d=v$. The rays and their complements are convex. This proves (1).

Finite common refinements of these finite covers give precompactness.
In a member of the product cover $\mathcal B_{u,v}^3$ at least two
factors are the same branch. The median belongs to that branch by
convexity. This proves uniform continuity. The separation assertion
follows from the initial uniformity description. Finally, each branch
is $\sigma$-open as the complement of a fiber of a continuous gate.
For (3) apply the compact-to-Hausdorff argument.
See \cite[Theorems~3.12, 4.1 and Lemma~3.18]{Me-MedIntr}.
\end{proof}

For a median pretree, $\tau_m$ is exactly the shadow topology and
is Hausdorff by Remark~\ref{r:med}(3). For a linearly ordered set we
recover the interval uniformity. On $2^I$ a nontrivial chain interval
changes just one coordinate. Hence $\mathcal U_m$ is the product
uniformity. In contrast, in an atomless Boolean algebra every nontrivial
interval contains a square. Indeed, split the symmetric difference of
its endpoints into two nonzero disjoint parts and change these parts
independently. Here the intrinsic topology is indiscrete.

We will use the following extension of the finite rank separation
result \cite[Theorems~5.2 and~5.3]{Me-MedIntr}.

\begin{lem}\label{l:med-chain}
Suppose that every interval of $X$ has subinfinite rank.
For each $a\ne b$ there is a nontrivial chain interval
$[c,d]\subseteq[a,b]$ with $c<_a d$. In particular $X\in(T_2^m)$.
There is a $\tau_m$-continuous median morphism $u\colon X\to[0,1]$
with $u(a)=0$ and $u(b)=1$.
\end{lem}
\begin{proof}
Work in $I=[a,b]$. If it is not a chain, take incomparable $p,q$
and put $r=p\wedge q$, $s=p\vee q$. Choose a wall of $I$ separating
$r$ and $q$. Every wall of $I$ cutting the smaller interval $[r,p]$
crosses the chosen wall. Indeed, on the square $r,p,q,s$ the former
separates $\{r,q\}$ from $\{p,s\}$ and the latter separates
$\{r,p\}$ from $\{q,s\}$. This follows also by orienting the
halfspace coordinates from $a$ and using meet and join.

Continue in $[r,p]$, always choosing walls of the original $I$.
The orders on the nested intervals agree with the restriction of
$\le_a$. Each new wall crosses all those chosen earlier. The process
must terminate, giving the required chain interval. Now
$\phi_{c,d}(a)=c$ and $\phi_{c,d}(b)=d$. On the Dedekind
compactification of the chain take a continuous increasing function
into $[0,1]$ separating $c,d$ with values $0,1$
\cite[Lemma~2.7]{Me-CircTop}. Compose its restriction with $\phi_{c,d}$.
\end{proof}

For a convex subalgebra $C$ the intrinsic topology of $C$ is the
relative topology and the same holds for the uniformities
\cite[Proposition~4.6]{Me-MedIntr}. In particular the gate onto an
arbitrary interval $I$ is continuous from $(X,\tau_m)$ into
$(I,\tau_m(I))$. For this last assertion, simply compose with each
chain gate of $I$ and use the nested gate identity.

\section{Fragmentability of median morphisms}\label{s:med-frag}

A monotone map between dendrons is fragmented
\cite[Theorem~3.15]{GM-D}. Compare also Theorem~\ref{monot}
and \cite[Theorem~11.4]{Me-CircTop} for ordered spaces. Composing
an MM function with a chain gate in the range gives a map into a
linearly ordered space. Its domain, however, may have branching
points or may contain squares. The following observation isolates
the question about the domain.

\begin{lem} \label{l:med-cuts}
Let $X$ be a median algebra with a topology $\tau$. Conditions
(1)--(3) below are equivalent. If the median $m\colon X^3\to X$
is continuous, they are also equivalent to (4).
\ben
\item For every median algebra $Y$ each $f\in M(X,Y)$ is fragmented
as a map $(X,\tau)\to(Y,\mathcal U_m)$.
\item Each $\chi_H$, $H\in\mathcal H(X)$, is fragmented.
\item No nonempty $A\subseteq X$ is split by a halfspace into two relatively dense subsets.
\item Every halfspace of $X$ is open or closed in $X$.
\een
More precisely, if $m$ is continuous, then for each $H\in\mathcal H(X)$
we have
\[
 \chi_H\text{ is fragmented}\quad\Longleftrightarrow\quad
 H\text{ is open or closed in }X.
\]
\end{lem}
\begin{proof}
$(1)\Rightarrow(2)$. Take the discrete two-element median algebra.
For a fixed $H$, fragmentability of $\chi_H$ means that each
nonempty $A\subseteq X$ has a nonempty relatively open part on
one side of the wall. This gives $(2)\Leftrightarrow(3)$.

$(3)\Rightarrow(1)$. By Lemma~\ref{simple-fr}(1) and
Proposition~\ref{p:med-branch}(1) it suffices to consider one branch
cover $\mathcal B_{u,v}$ of $Y$. The set $f^{-1}(B_v^u)$ and its
complement are convex, being inverse images of $[u,v)$ and $\{v\}$
under $\phi_{u,v}\circ f$. Hence each nonempty $A$ has a nonempty
relatively open part mapped into $B_v^u$ or into $S_v^u\subseteq B_u^v$.

Suppose now that $m$ is continuous. If one side of a wall is open,
(3) holds for this wall. Otherwise take $a\in H^c\cap\overline H$
and $b\in H\cap\overline{H^c}$. The closure of a convex set $C$ is
convex by continuity and $m(C,X,C)\subseteq C$. Thus
$I=[a,b]\subseteq\overline H\cap\overline{H^c}$. The continuous
gate $\phi_{a,b}$ preserves both sides, by convexity. Hence
$I=\phi_{a,b}(I)\subseteq\overline{\phi_{a,b}(H)}
\subseteq\overline{I\cap H}$, and similarly for $H^c$.
Both sides are dense in $I$, proving the last assertion and
$(2)\Leftrightarrow(4)$.
\end{proof}

Two further choices of range are worth mentioning. Under (2) an
MM function into a chain with a precompact convex uniformity is
fragmented for this uniformity. Indeed, given an entourage, cover
the chain by finitely many small convex sets. Each is the intersection
of an initial and a final segment. The inverse image of each segment
is a halfspace or is trivial. Successively restrict $A$ to nonempty
relatively open parts on which membership in each inverse image is
constant. Any member of the cover meeting the final image contains it.

If $Y$ is a compact topological median algebra and $M_c(Y,[0,1])$
separates points, (2) also suffices for fragmentation into $Y$ with
its compact uniformity. Indeed, each $h\circ f$, $h\in M_c(Y,[0,1])$,
is fragmented by the chain case. Apply Lemma~\ref{r:fr1}(2).

\begin{lem}[Finite interpolation]\label{l:med-interpolation}
Let $X$ be a topological median algebra. Suppose that the continuous
median morphisms $X\to[0,1]$ separate points.
Given $H\in\mathcal H(X)$ and a finite set $F\subset X$,
there exists $u\in M_c(X,[0,1])$ such that $u|_F=\chi_H|_F$.
\end{lem}
\begin{proof}
Let $P$ be the finite median subalgebra generated by $F$.
If $F$ meets both sides, choose $a\in P\setminus H$, $b\in P\cap H$
minimizing $|[a,b]\cap P|$. Then $[a,b]\cap P=\{a,b\}$, since any
intermediate point gives a smaller interval crossing the wall.
Thus on $P$ the gate $\phi_{a,b}$ takes the value $b$ on $H$ and
$a$ off $H$, by convexity. Choose $h\in M_c(X,[0,1])$ separating
$a,b$. Composing with a continuous monotone piecewise linear map,
normalize $h(a)=0$, $h(b)=1$. Now take $u=h\circ\phi_{a,b}$.
Only adjacency in $P$ was used. If $F$ misses one side, take a constant.
\end{proof}

\begin{thm}\label{t:med-frag}
Let every interval of a median algebra $X$ have subinfinite rank.
Equip $X$ with $\tau_m$ or any finer topology. Then every median
morphism $f\colon X\to Y$ is fragmented for the intrinsic uniformity
of $Y$. In particular this holds for any Hausdorff topological median
algebra $X$ of finite or subinfinite rank.
\end{thm}
\begin{proof}
By Lemma~\ref{l:med-cuts} it suffices to consider $\chi_H$ in the
topology $\tau_m$. Choose $a\notin H$, $b\in H$ and put $I=[a,b]$.
By convexity $\chi_H=\chi_{H\cap I}\circ\phi_{a,b}$. The gate into
$(I,\tau_m(I))$ is continuous, so it suffices to work on $I$
(Lemma~\ref{simple-fr}(2)).

The family $F=M_c(I,[0,1])$ is tame by Theorem~\ref{t:med-ind} and
separates points by Lemma~\ref{l:med-chain}. By finite interpolation,
$\chi_{H\cap I}\in\cls_p(F)$. To apply Theorem~\ref{f:sub-fr} when
$I$ is not compact, take the closure $L$ of the evaluation image of
$I$ in $[0,1]^F$. The coordinate functions on $L$ are tame by
Lemma~\ref{l_1}(3). Their pointwise closure consists of fragmented
functions by Theorem~\ref{f:sub-fr}. By compactness, its pullback
to $I$ is exactly $\cls_p(F)$. Apply Lemma~\ref{simple-fr}(2) again.
\end{proof}

In particular, under the interval hypothesis \emph{every halfspace
is open or closed} in $\tau_m$, by Proposition~\ref{p:med-branch}(2)
and Lemma~\ref{l:med-cuts}(4). The same holds for any finer topology.
For complete finite-rank median metric spaces this is Fioravanti's
Proposition~B \cite{Fioravanti}. See also \cite[Remark~4.3]{Fio-Cores}
for the passage to subalgebras of the metric completion.

\begin{proof}[A direct proof of the halfspace assertion]
Otherwise, as in Lemma~\ref{l:med-cuts}, both sides are dense in
an interval $I=[a,b]$, $a\notin H$, $b\in H$. This remains true
in every $J=[p,q]\subseteq I$ with $p\le_a q$, $p\notin H$, $q\in H$,
by the gate onto $J$. Start with $J=I$. The order is closed since
$x\le_a y$ iff $m(a,x,y)=x$ and $I$ is Hausdorff. As $q\not\le_a p$,
choose $d\in J\setminus H$, $c\in J\cap H$ with $d\not\le_a c$.
Put $r=c\wedge d$. Then $r\in[p,d]\subseteq H^c$ and $r\ne d$.

Choose a wall of $I$ separating $r,d$. Orienting its coordinate
from $a$, its values on $p,c,d,q$ are $0,0,1,1$, since $r=c\wedge d$.
Every wall cutting $[r,c]$ has values $0,1,0,1$ there. Thus each
such wall crosses the chosen wall. Repeating with $J=[r,c]$ gives
infinitely many pairwise crossing walls of $I$, a contradiction.
\end{proof}

\begin{cor}\label{c:med-Baire}
Under the assumptions of Theorem~\ref{t:med-frag}, if $X$ is
hereditarily Baire and the intrinsic uniformity of $Y$ is metrizable,
then $f$ has the point of continuity property. If, in addition, $X$ is Polish and
$Y$ is separable, then $f$ is of Baire class~$1$.
\end{cor}
\begin{proof}
Apply Lemma~\ref{Baire-1} with a metric inducing the intrinsic
uniformity of $Y$. Here Baire class~$1$ means that the inverse image
of every open set is $F_\sigma$. In particular we recover the
assertion for maps between dendrites.
\end{proof}

\begin{remark}\label{r:med-frag}
For a real-valued MM function on an algebra of subinfinite rank
with $\tau_m$ or any finer topology the conclusion holds also for
the usual uniformity of $\R$, even for unbounded functions.
\end{remark}
\begin{proof}
Work with $\tau_m$. It suffices to find in each nonempty $A\subseteq X$
a nonempty relatively open part on which $f$ is bounded. Indeed, on
this part apply Theorem~\ref{t:med-frag} to $f$ truncated to a compact
interval containing these values.

Otherwise, by restricting to a nonempty relatively open part
where $f\ge0$ or $f<0$ (Lemma~\ref{l:med-cuts}) and changing sign if necessary,
we may suppose that $f$ is unbounded above on every nonempty
relatively open part. Start with $A$. In each of the finitely many
current parts choose a point, then a common $t$ larger than all
their values, and in each part a second point with value $>t$.
By Lemmas~\ref{l:med-chain} and~\ref{l:med-interpolation} interpolate
$\chi_{\{f>t\}}$ on all these points by one $u\in M_c(X,[0,1])$.
In each part take two nonempty relatively open subsets given by
$u<1/3$ and $u>2/3$. Iteration gives an independent sequence,
contrary to Theorem~\ref{t:med-ind}.
\end{proof}

\begin{examples}\label{ex:med-frag}
\ben
\item The hypothesis on intervals is strictly weaker than subinfinite
rank, even for compact metrizable algebras. In $[0,1]^{\N}$ take
the closed median subalgebra
\[
 K=\{x:x_j>0\ \Longrightarrow\ x_i\le 1/j\quad(1\le i<j)\}.
\]
Indeed, each condition is a union of two closed convex sets, hence
is closed under medians. Each point has finite support, so every
interval lies in a finite product of chains. Yet the halfspaces
$\{x\in K:x_i>0\}$ cross pairwise, as is seen by taking two
sufficiently small positive entries or zeros in the two indicated
coordinates and zeros elsewhere.
\item Let $\mathcal D$ be a free ultrafilter on $\N$. The function
\[
 f\colon 2^{\N}\to\{0,1\},\qquad f(x)=\lim_{\mathcal D}x_n
\]
preserves the median. Indeed, for three inputs the sets of indices on which each input equals its limit have intersection in $\mathcal D$. Every basic open set contains both an eventually zero and an eventually one sequence. Thus $f$ is not fragmented. Compare
Remark~\ref{r:BernNotTame}. On $2^{\Z}$ the same construction gives the zeroth coordinate of an ultrafilter limit of shifts.
\een
\end{examples}

\begin{exer}\label{ex:med-support}
In $[0,1]^{\N}$ take the nonincreasing sequences
of finite support, with the relative topology and coordinatewise
median. Show that every interval has finite rank, but
$x\mapsto|\operatorname{supp}x|$ is a median morphism which is not
fragmented for the usual uniformity of $\R$. Compare
Remark~\ref{r:med-frag}.
\end{exer}

\section{Tameness and Banach representations}\label{s:med-action}

Let $K$ be a compact topological median algebra. We say that an
action on $K$ is \emph{median-preserving} if each translation is
a median morphism. For a group action these morphisms are
automorphisms. We write $\Aut(K,m)$ for the group of median-preserving
homeomorphisms with the compact-open topology. On a compact LOTS this
group may be larger than $H_+(K)$ of Definition~\ref{c-ordMaps}.
For instance, $x\mapsto1-x$ on $[0,1]$ preserves the median.

\begin{prop}\label{p:med-criterion}
Suppose $F=M_c(K,[0,1])$ separates points. The following conditions
are equivalent.
\ben
\item $F$ is a tame family.
\item Every halfspace of $K$ has a fragmented characteristic function.
\item Every member of $M(K,[0,1])$ is fragmented.
\een
The supremum of the sizes of finite independent families in $F$
is the rank of $K$.
\end{prop}
\begin{proof}
By Lemma~\ref{l:med-interpolation}, $\chi_H\in\cls_p(F)$ for every
halfspace $H$. Apply Theorem~\ref{f:sub-fr} to obtain (1)$\Rightarrow$(2).
Lemma~\ref{l:med-cuts} gives (2)$\Rightarrow$(3). Since the median
identity passes to pointwise limits, $\cls_p(F)\subseteq M(K,[0,1])$.
Use Theorem~\ref{f:sub-fr} again for (3)$\Rightarrow$(1).

For the last assertion take any $k$ pairwise crossing walls. On a finite
set of witnesses for the $2^k$ patterns interpolate the corresponding
characteristic functions by Lemma~\ref{l:med-interpolation}. The reverse
inequality follows from Theorem~\ref{t:med-ind}. Compare
\cite[Theorem~3.3]{Me-TameMedian}.
\end{proof}

\begin{thm}\label{t:FiniteRankTame}
Let $K$ be a compact topological median algebra such that each interval
has subinfinite rank. Let a semitopological semigroup $S$ act
separately continuously on $K$ by median morphisms.
\ben
\item The system $(S,K)$ is tame.
\item It admits a proper weakly continuous representation on a
Rosenthal Banach space $V$. For a jointly continuous action the
representation can be chosen strongly continuous. If $K$ is metrizable,
$V$ can be taken separable.
\item For a topological group $G$ the action is automatically jointly
continuous and the representation can be chosen strongly continuous
and isometric.
\een
\end{thm}
\begin{proof}
(1) The topology of $K$ is intrinsic by Lemma~\ref{l:med-chain} and
Proposition~\ref{p:med-branch}(3). Every $p\in E(S,K)$ preserves
the median, since the median identity passes to pointwise limits.
Thus $p$ is fragmented by Theorem~\ref{t:med-frag}. Apply
Theorem~\ref{t:EnvTame}.

(2) The bounded $S$-invariant family $M_c(K,[0,1])$ separates
points by Lemma~\ref{l:med-chain} and is tame by
Theorem~\ref{t:med-frag} and Proposition~\ref{p:med-criterion}.
Apply Theorems~\ref{t:WRN}(1) and~\ref{t:general}.

(3) For groups the operators are onto isometries. Joint continuity
follows from Theorem~\ref{t:med-G-extension} below applied to $K$,
which is its own completion. Its proof is independent of this theorem.
\end{proof}

For continuous group actions in finite rank this is
\cite[Theorem~5.2]{Me-TameMedian}. In this case the direct proof
of (2) is particularly short. By Theorem~\ref{t:med-ind} the size
of any independent family in $F$ is bounded by the rank. To get
a representation on a \emph{single} Rosenthal space in the
nonmetrizable case, the separating family in (2) is important.
By itself (1) gives Rosenthal approximability
(Theorem~\ref{t:Bomba}). For the tame Ellis semigroup see
Lemma~\ref{l:both}(2) and Theorem~\ref{t:Srepr}.

\begin{cor}\label{c:med-aut}
Let $K$ be as in Theorem~\ref{t:FiniteRankTame}. Then $\Aut(K,m)$
is Rosenthal representable as a topological group.
\end{cor}
\begin{proof}
Represent the natural action by Theorem~\ref{t:FiniteRankTame}(3).
As in the proof of Theorem~\ref{t:GrRepr}, $g\mapsto h(g^{-1})$
is a topological embedding into $\Is(V)$. Indeed, strong convergence
implies uniform convergence of the inverse transformations on $K$,
since finitely many evaluations determine the weak-star entourages
on the embedded copy of $K$.
\end{proof}

\begin{thm}\label{t:pretree}\cite[Theorems~3.14 and~4.7]{GM-D}
For every compact median pretree $X$ the natural action of
$G=\Aut(X,m)$ on $X$ is Rosenthal representable and tame.
The group $G$ is Rosenthal representable. For every dendron $D$
we have $\Aut(D,m)=H(D)$.
\end{thm}
\begin{proof}
Use Remark~\ref{r:med}(1), Proposition~\ref{p:med-branch} and the
two preceding results. On a dendron the betweenness of three distinct
points is determined by separation, hence is preserved by every
homeomorphism (Example~\ref{ex:median}(1)).
\end{proof}

\begin{cor}\label{c:DisWRN}
Every compact topological median algebra whose intervals have
subinfinite rank is a WRN space. In particular this holds for every
compact median pretree and every dendron.
\end{cor}
\begin{proof}
Take the trivial group in Theorem~\ref{t:FiniteRankTame}.
\end{proof}

\begin{remark}\label{r:semigr}
For a jointly continuous monoid action on a dendron, monotonicity
of each translation suffices for Rosenthal representability of the
system \cite[Remark~3.18]{GM-D}. In contrast with homeomorphisms,
even continuous selfmaps of an interval need not be monotone.
For a separately continuous action by monotone maps we have the
weak representation of Theorem~\ref{t:FiniteRankTame}(2).
\end{remark}

\section{Minimal median compactifications}\label{s:med-MMC}

Let $(X,\sigma)$ be a topological median algebra. A \emph{median
compactification} is a continuous median morphism $\nu\colon X\to K$
with dense image in a compact topological median algebra. As usual,
$\nu$ is \emph{proper} if it is a topological embedding. For a median
$G$-compactification we require in addition that $\nu$ be a $G$-map
and that the action on $K$ be jointly continuous and median-preserving.

\begin{thm}\label{t:med-MMC}\cite[Theorem~4.2 and Proposition~4.8]{Me-MedIntr}
Let $X\in(T_2^m)$. The completion
\[
 \nu_m\colon (X,\mathcal U_m)\longrightarrow \widehat X
\]
is a proper median compactification of $(X,\tau_m)$. It is minimal.
That is, for every proper median compactification $\eta\colon X\to L$
of $(X,\tau_m)$ there is a unique continuous surjective median morphism
$q\colon L\to\widehat X$ with $q\eta=\nu_m$. Moreover the compact
topology of $\widehat X$ is intrinsic.
\end{thm}
\begin{proof}
The completion is compact by precompactness. By
Proposition~\ref{p:med-branch}(2) the median extends continuously
to $\widehat X^3$ and satisfies the median identities by density.

Identify $X$ with its image in $L$. For each nontrivial chain
interval $[u,v]_X$ use the gate $\phi^L_{u,v}$ in $L$. The two sets
\[
 \{z\in L:\phi^L_{u,v}(z)\ne v\},\qquad
 \{z\in L:\phi^L_{u,v}(z)\ne u\}
\]
form an open cover of $L$, hence a uniform cover. Its restriction to
$X$ is $\mathcal B_{u,v}$. Thus the uniformity induced from $L$
contains $\mathcal U_m$. The extension property of completion gives
$q$, which is onto by compactness and preserves the median by density.

For the last assertion observe that every original chain gate extends
to a gate in $\widehat X$ onto the closure of its interval. Indeed,
the gate in $\widehat X$ maps the dense set $X$ onto $[u,v]_X$.
The closure is still a chain, since comparability from $u$ is a
closed condition. The extended gates separate points of $\widehat X$.
To see this, embed $(X,\mathcal U_m)$ uniformly in the product of the
completions of the chain intervals by the diagonal of its gates.
Its closure realizes $\widehat X$. Each chain interval has its
subspace uniformity by the retraction and inclusion
\cite[Proposition~4.6]{Me-MedIntr}, so the coordinates of this
embedding extend to precisely the gates just described. Now use
Proposition~\ref{p:med-branch}(3).
\end{proof}

We call $\nu_m$ the \emph{Minimal Median Compactification} (MMC)
\index[t]{minimal median compactification}
and write $\partial_m X=\widehat X\setminus X$. Here minimality
refers to the order of compactifications. It imposes no minimality
condition on a dynamical system. If, in addition, every interval
is compact in $\tau_m$, then the MMC is the \emph{unique} proper
median compactification of $(X,\tau_m)$
\cite[Proposition~4.9]{Me-MedIntr}.
Indeed, take $q\colon L\to\widehat X$ as in Theorem~\ref{t:med-MMC}.
For $u,v\in X$, the gate in $L$ onto $[u,v]_L$ sends the dense
set $X$ onto the compact set $[u,v]_X$. Hence $[u,v]_L=[u,v]_X$.
If $q(a)=q(b)$, the two points $m(u,a,v)$ and $m(u,b,v)$ of $X$
have the same image under $q$, and so coincide. By continuity this
equality holds for all $u,v\in L$. Taking $u=a,v=b$ gives $a=b$.

\begin{prop}\label{p:med-metrizable}
If $(X,\tau_m)$ is separable and metrizable, then its MMC is
metrizable \cite[Theorem~7.4]{Me-MedIntr}.
\end{prop}
\begin{proof}
Choose countably many chain gates already generating the topology.
Indeed, write each member of a countable base as a union of finite
intersections of inverse images of open rays and use the Lindel\"of
property of each base member. The corresponding chain intervals
are second countable in their order topologies. Their Dedekind
compactifications are metrizable by \cite[Lemma~7.2]{Me-MedIntr}.
Take the closure of the diagonal image in the countable product
of these compact lines. This is a proper median compactification.
By minimality it maps continuously onto $\widehat X$, which is
therefore compact metrizable.
\end{proof}

\subsection{Extension of the action}\label{s:med-extension}

Each median automorphism permutes the chain intervals and their
branch covers. It is therefore a uniform automorphism and extends
to a homeomorphic median automorphism of $\widehat X$. The main point
is continuity with respect to the acting group.

\begin{thm}\label{t:med-G-extension}\cite[Theorem~8.1]{Me-MedIntr}
Let a topological group $G$ act on $X\in(T_2^m)$ by median
automorphisms. If the orbit maps $G\to(X,\tau_m)$ are continuous,
then the action extends uniquely to a jointly continuous action
on the MMC. In particular the original action on $(X,\tau_m)$
is jointly continuous.
\end{thm}
\begin{proof}
We show that $\mathcal U_m$ is $G$-bounded. Fix a nontrivial
chain interval $[u,v]$, ordered from $u$, and put
\[
 \phi=\phi_{u,v},\qquad u_g=\phi(g^{-1}u),\quad v_g=\phi(g^{-1}v).
\]
By continuity at $e$ choose a neighborhood $V$ of $e$ such that
$u_g<v_h$ whenever $g,h\in V$. Indeed, use the two open rays
determined by an interior point of the interval, or the singletons
$\{u\},\{v\}$ if the endpoints are adjacent.

We claim that every $Vx$ lies in one member of $\mathcal B_{u,v}$.
Otherwise there are $g,h\in V$ with $\phi(gx)=v$, $\phi(hx)=u$.
Apply $g^{-1}$ and $h^{-1}$, respectively, to the two median
identities and then apply the median morphism $\phi$. This gives
\[
 m(u_g,\phi(x),v_g)=v_g,\qquad m(u_h,\phi(x),v_h)=u_h.
\]
On the chain it follows that $v_g\le\phi(x)\le u_h$, a contradiction.
For a finite common refinement intersect the corresponding
neighborhoods of $e$. Thus $\mathcal U_m$ is an equiuniformity by
Exercise~\ref{exer:Gbound}. Apply Lemma~\ref{l:completion1}(2).
The action law, equivariance of the median and uniqueness follow
by density.
\end{proof}

Whenever $\eta$ in Theorem~\ref{t:med-MMC} is a proper median
$G$-compactification, $q$ is automatically equivariant.
For a median endomorphism $T$ of $X$, a continuous extension to
$\widehat X$ exists precisely when $T$ is uniformly continuous for
$\mathcal U_m$. Necessity follows from compactness, and sufficiency
from completion. The extension preserves the median by density.
Continuity alone does not suffice. On $\Q$ the increasing step
function with values $0,1$ and a jump at an irrational cut has no
continuous extension to the Dedekind compactification.

\begin{thm}\label{t:med-MMC-rep}
Let $X$ have subinfinite rank and let $G$ act as in
Theorem~\ref{t:med-G-extension}. The compact $G$-system $\widehat X$
is Rosenthal representable and tame. In particular $(X,\tau_m)$
and $\partial_m X$ are Rosenthal representable $G$-spaces.
\end{thm}
\begin{proof}
By Lemma~\ref{l:med-chain} the MMC exists. Its compact topology
is intrinsic, so the family $M_c(\widehat X,[0,1])$ separates points
by chain gates and increasing functions on compact lines.
By Lemma~\ref{l_1}(3) an independent sequence in this family would
remain independent on $X$, contradicting Theorem~\ref{t:med-ind}.
Now apply Theorems~\ref{t:med-G-extension}
and~\ref{t:WRN}. Restrict the representation to the two invariant
subspaces.
\end{proof}

For the finite rank case see \cite[Corollaries~8.3 and~8.4]{Me-MedIntr}.
In this case the MMC has the same rank as $X$
by \cite[Lemma~12.3.4]{Bow-Med}. The proof above uses only the
subinfinite rank of the dense algebra. Compare the argument for
the Roller compactification in \cite[Remark~5.8]{Me-TameMedian}.
The boundary $\partial_m X$ need not be closed.

\section{Ends, Roller compactifications and metric examples}\label{s:med-examples}

\begin{cor}\label{c:Ends}
Let $X$ be a weakly complete median pretree, in particular a
$\Z$-tree. Suppose that a topological group $G$ acts monotonically
on $X$ and all orbit maps $G\to(X,\tau_s)$ are continuous.
Then the induced action on the end compactification
\[
 \widehat X=X\cup\operatorname{Ends}(X)
\]
is jointly continuous, Rosenthal representable and tame.
For a $\Z$-tree this compactification is zero-dimensional.
\end{cor}
\begin{proof}
Recall that weak completeness means that every nonempty bounded
convex linear subset is a regular interval, closed, open or half-open,
with endpoints in $X$. This holds for finite intervals. By
\cite[Theorem~4.11]{Me-MedIntr} the MMC in this case coincides with
the end compactification of \cite[Section~11]{Mal14}.
Apply Theorems~\ref{t:med-G-extension} and~\ref{t:med-MMC-rep}.
The last assertion follows from the finite-interval case below.
\end{proof}

For an abstract group take the discrete topology, as in the application
of \cite[Corollary~4.8]{GM-D} to Example~\ref{ex:median}(3).
For a topological group continuity of the individual transformations
alone does not suffice. Let $\Z$ with its $3$-adic topology act by
translations on the simplicial line with vertex set $\Z$.
All translations are median automorphisms. Yet $3^k\to0$ in the
group, whereas $3^k\cdot0$ does not converge to the isolated vertex $0$.

\subsection{Two constructions}\label{s:med-two}

The closure of the halfspace embedding of Section~\ref{s:med-rank}
in $2^{\mathcal H(X)}$ is called the \emph{Roller compactification}
$X^R$.\index[t]{Roller compactification}
It is defined algebraically. A given topology on $X$ need not make
all the halfspaces clopen. For an abstract group acting by median
automorphisms the induced action on $X^R$ permutes the coordinates.
For $X$ of subinfinite rank this compact $G_d$-system is Rosenthal
representable \cite[Corollary~5.4 and Remark~5.8]{Me-TameMedian}.
Indeed, the extended halfspace coordinates form an invariant
separating tame family by the density argument of
Theorem~\ref{t:med-MMC-rep}.

When do the MMC and the Roller compactification coincide?
The following observation will also be useful for testing tameness.

\begin{lem}\label{l:med-uniform-separation} \AIproofmark[OpenAI Codex]
Two nonempty convex subsets $A,B$ of a median algebra $X$ are
uniformly separated for $\mathcal U_m$ iff for some nontrivial
chain interval $[u,v]$ we have $A\subseteq S_u^v$ and $B\subseteq S_v^u$.
\end{lem}
\begin{proof}
The two endpoint fibers of a nontrivial chain gate are disjoint
halfspaces. They need not be complementary.
Two points lie in no common member of $\mathcal B_{u,v}$ precisely
when they lie in opposite endpoint fibers. This gives sufficiency.

Conversely, suppose some entourage misses $A\times B$. By
Proposition~\ref{p:med-branch}(1) finitely many branch covers suffice
to separate every $x\in A$ from every $y\in B$. Thus finitely many
rectangles $C_i\times D_i$ cover $A\times B$, where $C_i,D_i$ are
the two endpoint fibers of a chain gate, taken in either order.

Choose $(x,y)\in A\times B$ minimizing the size of the nonempty set
$J(x,y)=\{i:x\in C_i,\ y\in D_i\}$. For $z\in A$ we have
$m(x,z,y)\in A$ and
\[
 J(m(x,z,y),y)=J(x,y)\cap J(z,y).
\]
Indeed, if $y\in D_i$ then $y\notin C_i$, so the median belongs
to $C_i$ iff both $x,z$ do. By minimality $J(x,y)\subseteq J(z,y)$.
Similarly $J(x,y)\subseteq J(x,w)$ for every $w\in B$. Hence any
one $i\in J(x,y)$ gives $A\subseteq C_i$, $B\subseteq D_i$.
\end{proof}

Call $u,v$ \emph{adjacent} if $[u,v]=\{u,v\}$ and $u\ne v$.
A wall separating them is said to be \emph{dual} to this pair.
Its sides are the fibers of $\phi_{u,v}$, by convexity.

\begin{prop}\label{p:med-Roller} \AIproofmark[OpenAI Codex]
For a median algebra $X$ the following conditions are equivalent.
\ben
\item Every interval of $X$ is finite.
\item Every wall is dual to an adjacent pair.
\item Each $\chi_H$, $H\in\mathcal H(X)$, is uniformly continuous
for $\mathcal U_m$.
\item $X\in(T_2^m)$ and the identity on $X$ extends to a
homeomorphism $X^R\to\widehat X$.
\een
In this case the MMC is zero-dimensional.
\end{prop}
\begin{proof}
$(1)\Rightarrow(2)$. Join two points on opposite sides of the wall
by a maximal chain in their interval. The chain crosses the wall
at two consecutive points, which are adjacent by maximality.

$(2)\Rightarrow(1)$. Fix $a\ne b$. The set of halfspaces missing
$a$ and containing $b$ is compact in $2^X$, since the median
identities and the two prescribed values are closed conditions.
Each such halfspace is isolated by its values on a dual pair.
Thus there are only finitely many. They separate points of $[a,b]$,
since any wall cutting $[a,b]$ separates $a,b$. Hence $[a,b]$ is
finite. Compare M.~Roller \cite[Theorem~8.4]{Roller}.

$(2)\Leftrightarrow(3)$. Each gate onto an adjacent pair is uniformly
continuous. For the converse use Lemma~\ref{l:med-uniform-separation}
with $A=H$, $B=H^c$. The two endpoint fibers exhaust $X$, so
the gate has just two values. Its endpoints are therefore adjacent.

$(3)\Leftrightarrow(4)$. The uniformity induced by $X^R$ always
contains $\mathcal U_m$, since each branch cover is refined by
the partition into a branch and its complement. Under (3) the two
uniformities coincide. Conversely, under (4) the halfspace coordinates
extend continuously to $\widehat X$ and hence are uniformly continuous.
For $(1)\Rightarrow(4)$ see \cite[Theorems~5.4 and~5.6]{Me-MedIntr}.
\end{proof}

\begin{exer}\label{ex:med-rational}
For the usual median on $\Q$ show that the MMC is the extended
real line. Describe the fibers of the canonical map
$\Q^R\to\widehat{\Q}$ over a rational, an irrational and each
of the two endpoints. Show that $\Q^R$ is not metrizable.
\end{exer}

\begin{example}\label{ex:med-shift}
The rank assumption on the individual intervals in
Theorem~\ref{t:FiniteRankTame} does not suffice in
Theorem~\ref{t:med-MMC-rep}. Let $X$ consist of the finite subsets
of $\Z$ with the median inherited from $2^{\Z}$. Each interval is
finite. Adjacent pairs differ in one coordinate. Hence all walls
are coordinate walls by Proposition~\ref{p:med-Roller}, and density
gives $\widehat X=2^{\Z}$. Translation of subsets induces
the Bernoulli shift, which is not tame (Remark~\ref{r:BernNotTame}).
\end{example}

Suppose now that $(X,m,\sigma)$ is a topological median algebra
with compact intervals. Taking \emph{all} intervals with their
given compact topologies, define
\[
 \nu\colon X\longrightarrow\prod_{a,b\in X}[a,b],\qquad
 x\longmapsto(\phi_{a,b}(x))_{a,b\in X},\qquad
 X^{\mathrm{RF}}=\overline{\nu(X)}.
\]
This is the \emph{Roller--Fioravanti compactification}
\index[t]{Roller--Fioravanti compactification}
(see \cite{Fioravanti,Me-TameMedian}). It is a continuous injective
median compactification.

\begin{prop}\label{p:med-RF}\cite[Proposition~6.1]{Me-MedIntr}
If $X\in(T_2^m)$, then $\nu$ induces $\tau_m$ on $X$ and
$X^{\mathrm{RF}}$ is canonically the MMC of $(X,\tau_m)$.
In particular $\nu$ is a topological embedding of $(X,\sigma)$
if and only if $\sigma=\tau_m$.
\end{prop}
\begin{proof}
On each interval $I$ the compact topology from $\sigma$ is the
intrinsic topology by convexity, \cite[Proposition~4.6]{Me-MedIntr}
and Proposition~\ref{p:med-branch}(3). Every gate onto $I$ is
uniformly continuous for the intrinsic uniformities, since composing
with a chain gate of $I$ gives that same chain gate on $X$.
Conversely our product includes all the chain gates. Thus its
induced uniformity is exactly $\mathcal U_m$.
\end{proof}

For instance, identify the origins of countably many copies of
$[0,1]$ and use the path metric on the resulting hedgehog.
Its intervals are compact. Every basic shadow neighborhood of the
origin contains all but finitely many arms. Hence the shadow topology
is compact, and the tips of distinct arms converge to the origin in
this topology, while their distance from it is one. Here $\nu$ is
a continuous bijection which is not a homeomorphism
\cite[Example~6.5]{Me-MedIntr}.

\begin{cor}\label{c:med-metric}
For every continuous isometric action of a topological group $G$
on a complete finite-rank median metric space $X$, the metric
$G$-compactification is Rosenthal representable and tame.
\end{cor}
\begin{proof}
In a median metric space the median is the unique common point of
the three metric intervals of a triple, so isometries preserve it.
Under the given hypotheses $X$ is locally convex with compact
intervals \cite[Lemma~2.10 and Corollary~2.20]{Fioravanti}.
Its orbit maps are continuous also for $\tau_m$. Apply
Proposition~\ref{p:med-RF} and Theorem~\ref{t:med-MMC-rep}.
By \cite[Proposition~4.21]{Fioravanti}, the identity on $X$ extends
to a homeomorphism of the Roller--Fioravanti compactification onto
the horofunction compactification. This identification is equivariant
by density. See also \cite[Corollaries~5.6 and~5.7]{Me-TameMedian}.
\end{proof}

This gives a partial answer to Question~\ref{q:tame} in
Section~\ref{s:horo}. No fixed point of $G$ in $X$ is needed.

\subsection{Tameness of the two actions}\label{s:med-orbit-test}

The rank condition in Theorem~\ref{t:med-MMC-rep} concerns
\emph{all} walls of $X$. For a given action we can test one orbit
at a time. In passing from $X^R$ to the MMC we must take account of
uniform separation.

\begin{thm}\label{t:med-orbit-test} \AIproofmark[OpenAI Codex]
Let a group $G$ act by median automorphisms on a median algebra $X$.
\ben
\item The $G_d$-system $X^R$ is tame iff no orbit of a wall contains
an infinite family of pairwise crossing walls.
\item Under the assumptions of Theorem~\ref{t:med-G-extension},
the $G$-system $\widehat X$ is tame iff no nontrivial chain
interval $[a,b]$ with endpoint fibers $A_0=S_a^b$, $A_1=S_b^a$
admits a sequence $(g_n)$ in $G$ such that
\[
 g_i^{-1}A_\epsilon\cap g_j^{-1}A_\delta\ne\varnothing
 \qquad(i\ne j,\quad \epsilon,\delta\in\{0,1\}).
\]
\een
\end{thm}
\begin{proof}
For a compact $G$-system $K$ it suffices to test tameness of the
individual orbits $fG$ for $f$ in a point-separating family in
$C(K)$. Indeed, if all these orbits are tame, then for every
$p\in E(K)$ each $f\circ p$ is fragmented by Theorem~\ref{t:tame-f}.
Hence $p$ is fragmented by Lemma~\ref{r:fr1}(2). Apply
Theorem~\ref{t:EnvTame}. In both cases below independence of
continuous functions can be tested on $X$ by Lemma~\ref{l_1}(3).

(1) Take the extended halfspace coordinates. On $X$ we have
$\chi_H\circ g=\chi_{g^{-1}H}$. As in Theorem~\ref{t:med-ind},
independence is equivalent to pairwise crossing of the corresponding
walls, by the finite Helly property (Fact~\ref{f:med-walls}(2)).

(2) If the displayed intersections are nonempty, the same Helly
property realizes every finite choice of one fiber for each index,
since all the translated fibers are convex.
Compose the extended gate onto the completion of $[a,b]$ with a
continuous increasing function taking $a,b$ to $0,1$, respectively.
Its translates by the $g_n$ are independent, with thresholds
$1/3$ and $2/3$.

Conversely, $M_c(\widehat X,[0,1])$ separates points by the extended
chain gates (proof of Theorem~\ref{t:med-MMC}) and
\cite[Lemma~2.7]{Me-CircTop}. If $\widehat X$ is not tame,
some member $f$ has independent translates $fg_n$ with thresholds
$s<t$. The convex sets $\{x\in X:f(x)<s\}$ and $\{x\in X:f(x)>t\}$
are uniformly separated since $f$ is uniformly continuous on
$\widehat X$. By Lemma~\ref{l:med-uniform-separation} they lie in
opposite endpoint fibers of a single chain interval in $X$.
Independence gives all the required intersections.
\end{proof}

\begin{exer}\label{ex:med-permutation}
Let $G$ act by permutations on a set $I$ and let $X$ consist of
all finite subsets of $I$ as in Example~\ref{ex:med-shift}.
Show that $X^R=\widehat X=2^I$ and that the induced $G_d$-action
is tame iff it is equicontinuous iff every orbit in $I$ is finite.
\end{exer}

For $X\in(T_2^m)$ the identity induces a continuous surjection
$X^R\to\widehat X$ by the proof of Proposition~\ref{p:med-Roller}.
It is equivariant by density. Thus tameness of $X^R$ implies
tameness of the MMC by Lemma~\ref{l:both}(1). The converse can fail
even for a shift.

\begin{example}\label{ex:med-WAP-Roller} \AIproofmark[OpenAI Codex]
The action on the MMC can be WAP while the action on the Roller
compactification has the full two-shift as a factor.
\end{example}
\begin{proof}
Consider the shift-invariant variant of Example~\ref{ex:med-frag}(1)
\[
 K=\{x\in[0,1]^{\Z}:x_j>0\ \Longrightarrow\
 x_i\le (1+|i-j|)^{-1}\quad(i\ne j)\}.
\]
Each condition is a union of two closed convex sets. Thus $K$ is a
compact median algebra. Fixing one positive $x_i$ bounds $|i-j|$
for all $j$ with $x_j>0$. Hence each point has finite support and
each interval has finite rank. The gates onto $[0,e_i]$ read the
coordinates, so $K$ is its own MMC.

For the shift $T$ we have $T^nx\to 0$ as $|n|\to\infty$ for every
$x\in K$. Thus $f\circ T^n$ converges weakly to the constant $f(0)$
for every $f\in C(K)$, by bounded convergence. This proves WAP.
On the other hand, the halfspaces $H_i=\{x:x_i>0\}$ form one orbit.
Every finite support occurs, by taking equal sufficiently small
positive entries on it. Hence the extended coordinates $\chi_{H_i}$
map $K^R$ equivariantly onto $2^{\Z}$, by density. This factor
is not tame (Remark~\ref{r:BernNotTame}). Notice that $H_i$ and
its complement are not uniformly separated in $K$. Indeed,
$t e_i\in H_i$ tends to $0\notin H_i$ as $t\downarrow 0$.
\end{proof}

\section{Sarnak's conjecture and Rosenthal spaces}\label{s:med-Sarnak}

Let $\mu$ be the M\"obius function. Thus $\mu(1)=1$,
$\mu(n)=(-1)^k$ if $n$ is a product of $k$ distinct primes, and
$\mu(n)=0$ otherwise. For a continuous selfmap $T$ of a compact
space $X$ consider the condition
\begin{equation}\label{eq:med-Mobius}
 \lim_{N\to\infty}\frac1N\sum_{n=1}^N\mu(n)f(T^nx)=0
 \qquad (x\in X,\ f\in C(X)).
\end{equation}
We say that $(X,T)$ is \emph{M\"obius disjoint}.
\index[t]{M\"obius disjointness}
Sarnak's conjecture predicts \eqref{eq:med-Mobius} for every compact
metrizable system of zero topological entropy. We will use the
following results of Huang, Wang and Ye.

\begin{fact}\label{f:med-HWY}\cite[Theorems~1.2 and~1.8, arXiv version]{HWY-Mobius}
Let $\sigma$ be a homeomorphism of a compact metrizable space $Y$.
\ben
\item If every $\sigma$-invariant Borel probability measure has
discrete spectrum, then $(Y,\sigma)$ is M\"obius disjoint.
\item Every tame cascade $(Y,\sigma)$ is M\"obius disjoint.
\een
\end{fact}

\begin{thm} \label{t:SMDC} \cite[Theorem~6.2]{Me-TameMedian}
Let $K$ be a compact metrizable median algebra of finite rank and let
$T$ be a homeomorphic median automorphism of $K$. Then $(K,T)$
satisfies Sarnak's M\"obius Disjointness Conjecture.
\end{thm}
\begin{proof}
Apply Theorem~\ref{t:FiniteRankTame} to the $\Z$-action generated
by $T$ and then Fact~\ref{f:med-HWY}(2).
\end{proof}

For dendrites every homeomorphism qualifies
\cite[Remark~6.4]{GM-D}. For homeomorphisms of local dendrites this
conclusion was obtained by E.H.~el Abdalaoui, G.~Askri and H.~Marzougui
\cite[Theorem~4.1 and Corollary~4.2, arXiv version]{EAM-dend}, who proved it
more generally for monotone local dendrite maps. The same conclusion holds for metrizable
circularly ordered cascades by Theorem~\ref{t:CoisWRN}.
We next treat a continuous endomorphism. This case is raised in
\cite[Remark~6.5]{Me-TameMedian}. A point of $X$ need not have a
past under $T$.
We will apply the discrete spectrum criterion to a two-sided sequence associated with one forward orbit.

\begin{lem}\label{l:med-Mobius}
Let $T\colon X\to X$ be continuous on a compact space and $f\in C(X)$.
If $\{f\circ T^n:n\ge0\}$ is a tame family, then
\eqref{eq:med-Mobius} holds for this $f$ at every $x\in X$.
\end{lem}
\begin{proof}
Fix $x\in X$, put $R=\|f\|_\infty$ and define $y\in[-R,R]^{\Z}$
by $y_n=f(T^nx)$ for $n\ge0$ and $y_n=0$ for $n<0$. Let $Y$ be the
closure of its two-sided orbit under the left shift $\sigma$. Thus
$Y$ is compact metrizable and $\sigma|_Y$ is a homeomorphism.

Every $z\in Y$ is zero or has a tail of the form
$z_{m+j}=f(T^jw)$ for all $j\ge0$, with $m\ge0$ and $w\in X$.
Indeed, for limits of forward shifts take $m=0$, since the image
of $X$ under $w\mapsto(f(T^jw))_{j\ge0}$ is compact. For
$\sigma^{-m}y$ take $w=x$, and $\sigma^{-m}y\to 0$ as $m\to\infty$.

Given $n_i\uparrow\infty$, use Theorem~\ref{f:sub-fr} and diagonal
selection to make $f\circ T^{n_i+r}$ converge pointwise on $X$
along one subsequence for every $r\in\Z$, ignoring finitely many
negative exponents for each $r$. Then $\sigma^{n_i}z$ converges
along this subsequence for every $z\in Y$. Indeed, in coordinate
$k$ of the above tail formula use $r=k-m$.

For any invariant Borel probability $\nu$ on $Y$ put $Uu=u\circ\sigma$
on $L^2(Y,\nu)$. For every continuous $u$ its forward orbit is
relatively norm compact by dominated convergence. So is the backward
orbit, since unitarity gives
$\|U^{-n}u-U^{-k}u\|_2=\|U^ku-U^nu\|_2$. Thus the almost periodic
vectors are dense and $\nu$ has discrete spectrum
\cite[\S1.1]{HWY-Mobius}. Apply Fact~\ref{f:med-HWY}(1) to
$\sigma|_Y$, the point $y$ and $z\mapsto z_0$.
\end{proof}

\begin{cor}\label{c:med-forward}
Every tame compact $\N_0$-system satisfies \eqref{eq:med-Mobius}.
In particular this holds for every continuous median endomorphism of
a compact topological median algebra all of whose intervals have
subinfinite rank.
\end{cor}
\begin{proof}
Use Theorem~\ref{t:tame-f} and Lemma~\ref{l:med-Mobius}. For the
second assertion apply Theorem~\ref{t:FiniteRankTame} to the monoid
$\N_0=\{0,1,\ldots\}$. This answers the question in
\cite[Remark~6.5]{Me-TameMedian}.
\end{proof}

\begin{example}\label{ex:med-cubical}
Let $X$ be a median algebra of subinfinite rank. Every median
automorphism of $X$ induces a M\"obius disjoint cascade on its MMC,
by Theorem~\ref{t:med-MMC-rep} and Corollary~\ref{c:med-forward}.

More generally, every $\mathcal U_m$-uniformly continuous median
endomorphism induces a M\"obius disjoint $\N_0$-system on $\widehat X$.
Indeed, the extension preserves the median, so $M_c(\widehat X,[0,1])$
is invariant and the proof of Theorem~\ref{t:med-MMC-rep} applies.
Continuity alone does not suffice for extension, as the irrational
cut on $\Q$ in Section~\ref{s:med-extension} shows.
If all intervals are finite, uniform continuity is automatic by
Proposition~\ref{p:med-Roller}, since the inverse image of a halfspace
is a halfspace or is trivial.

For a metrizable example, take the vertices of a countable
finite-dimensional CAT(0) cube complex. This median algebra has
finite rank and finite intervals. By Proposition~\ref{p:med-Roller}
and \cite[Proposition~7.5]{Me-MedIntr} the MMC is the metrizable
Roller compactification. Every cubical automorphism induces such
a cascade. See \cite[Examples~6.3 and~6.4]{Me-TameMedian}.
\end{example}

We conclude with an application to power-bounded operators.

\begin{cor}[Generalized el Abdalaoui--Lin theorem]  \label{c:med-operator}
Let $A \colon V \to V$ be a power-bounded linear operator on a Rosenthal Banach
space $V$. Then for every $v\in V$
\[
            \frac1N\sum_{n=1}^N\mu(n)A^n v
               \longrightarrow 0 \quad\text{weakly in }V.
\]
More generally, for a power-bounded operator on any Banach space
the conclusion holds for each $v$ whose forward orbit contains
no $\ell_1$-sequence.
\end{cor}
\begin{proof}
Use the equivalent norm $\|w\|'=\sup_{n\ge0}\|A^nw\|$. On the
weak-star dual ball $K$ for this norm put $T\psi=A^*\psi$ and
$f_v(\psi)=\langle v,\psi\rangle$. Since $f_v\circ T^n=f_{A^nv}$
and $w\mapsto f_w$ is an isometry into $C(K)$, the forward orbit
of $f_v$ is tame by Theorem~\ref{f:sub-fr}. Apply
Lemma~\ref{l:med-Mobius} and scale $\psi$.
\end{proof}

\filbreak
\section*{Notes to Chapter~\thechapter}

The halfspaces of a median algebra play a central role in the
duality theory of M.~Roller \cite{Roller}. In particular, he
characterized the algebras with finite intervals by discreteness
of the space of proper halfspaces in the topology of pointwise
convergence \cite[Theorem~8.4]{Roller}. For walls, rank and the
lattice structure of intervals we refer to B.H.~Bowditch \cite{Bow-Med}.

For pretrees A.V.~Malyutin \cite{Mal14} studied the shadow topology
and the compactification by ends. In our joint work with E.~Glasner
\cite{GM-D} we proved the tameness of group actions on dendrons and
obtained Rosenthal representations. The study of functions of bounded
variation on median pretrees \cite{Me-PretrBV} led to a Helly type
selection theorem. For general median algebras the link between
independence and crossing walls gives another approach to selection
and to representations \cite{Me-TameMedian}.

E.~Fioravanti \cite{Fioravanti} extended the Roller construction to
median spaces with compact intervals. In particular, his identification
with the horofunction compactification is used in
Corollary~\ref{c:med-metric}. In \cite{Me-MedIntr} I used the gates
onto chain intervals to define the intrinsic uniformity and to extend
group actions to the MMC. For finite intervals this gives the classical
Roller compactification. Proposition~\ref{p:med-Roller} gives the
converse. The distinction between a wall and two uniformly separated
halfspaces reappears in Theorem~\ref{t:med-orbit-test}.

W.~Huang, Z.~Wang and X.~Ye \cite{HWY-Mobius} proved M\"obius
disjointness for tame metrizable cascades. Their discrete spectrum
criterion allows us to work with the forward orbit of just one
function (Lemma~\ref{l:med-Mobius}). E.H.~el Abdalaoui and M.~Lin
\cite[Theorem~2.11]{EL-Mobius} proved the weak convergence in
Corollary~\ref{c:med-operator} for invertible operators on Rosenthal
spaces with uniformly bounded integer powers. The forward orbit
argument dispenses with invertibility.

\chapter{Generalized amenability and tameness}
\label{s:GenAmenTam}

In this chapter, based on joint work with Eli Glasner
\cite{GM-UltraHom19}, we study two generalizations of the fixed point property. We call a topological group $G$ \emph{intrinsically tame}
if its universal minimal $G$-system $M(G)$ is tame, and
\emph{convexly intrinsically tame} if its universal irreducible affine
$G$-system $\mathrm{IA}(G)$ is tame. These properties generalize extreme
amenability and amenability, respectively
\cite{GM-Event-tame16,GM-MoreTame18}.

The universal minimal $G$-system provides a link between the theory
of topological groups and topological dynamics. See, for example,
\cite{Usp-min00,Usp-comp,GW3,GW4,KPT,Pest-old,Pe-nbook,GlasGut12,BMT17,Kwiat,BZ,GTZ,van-the}.
How small can $M(G)$ be? It is a singleton precisely when $G$ is
extremely amenable. For a noncompact locally compact group it is
always nonmetrizable \cite[Appendix~2, Theorem~A2.2]{KPT}.
For closed subgroups of $S_\infty$ the generic point problem was
solved by A.~Zucker~\cite{Zucker16}. For arbitrary Polish groups see
\cite[Theorems~1.1 and~1.2]{BMT17}. Here we are interested in the
dynamical complexity of $M(G)$ and $\mathrm{IA}(G)$.

One sufficient condition for intrinsic tameness is that $M(G)$
admit a compatible $G$-invariant circular order. We then say that
$G$ is \emph{intrinsically circularly ordered}. Indeed, every
circularly ordered compact $G$-system, even a nonmetrizable one,
is representable on a Rosenthal Banach space and hence is tame
(Theorem~\ref{t:CoisWRN}). A minimal compact linearly ordered
$G$-system is trivial, since its endpoints are fixed. The class of
minimal circularly ordered systems includes, for example, the
Sturmian systems (see Theorem~\ref{t:multi} and \cite{GM-CircOrd18}).
By a theorem of Pestov \cite[Theorem~6.6]{Pest-old}, the circle
$\T=\R/\Z$ itself is the universal minimal system of the Polish
group $H_+(\T)$ in the compact-open topology.

Let $G$ act effectively by order automorphisms on an infinite
linearly or circularly ordered set $X$. We call the action
\emph{ultrahomogeneous} if every order isomorphism between finite
subsets of $X$ is the restriction of some element of $G$.
Here $\tau_p$ denotes the topology of pointwise convergence on the
\emph{discrete} set $X$. Thus the pointwise stabilizers of finite
subsets form a neighborhood base at the identity.
For a linearly ordered set Pestov \cite[Theorem~5.4]{Pest-old}
proved that $(G,\tau_p)$ is then extremely amenable. In particular,
this holds for $\Aut(\Q_{<})$.

After some general results in Section~\ref{Sec:gener}, we prove in
Section~\ref{Sec:main} a circular analog of Pestov's theorem.
For every ultrahomogeneous action on an infinite circularly ordered
set $X$, the group $(G,\tau_p)$ is intrinsically circularly ordered
(Theorem~\ref{main-ultra}). The proof uses the extremely amenable
stabilizer of a point and a compactification $X_\infty$ obtained as
an inverse limit of finite circularly ordered sets. The remainder
$Z=X_\infty\setminus X$ is the universal minimal $G$-system and is
extremely proximal (Theorem~\ref{thm;ep}, see also
\cite[Theorem~4.9, arXiv v4]{GM-UltraHom19}). In particular, $M(G)$
and $\mathrm{IA}(G)$ are both tame (Remark~\ref{r:diagrams}).

If $X$ is countable, $M(G)$ is metrizable. In this case $X$ is
isomorphic to $\Q_\circ=\Q/\Z$. Indeed, cutting at a point and
deleting it gives a countable dense linear order without endpoints.
By ultrahomogeneity $G$ is dense in the full automorphism group.
The latter is a nonarchimedean Polish group, being closed in
$S_\infty$. For $G=\Aut(\Q_\circ)$ we have
\[
 M(G)\cong\Sp(\T;\Q_\circ),
\]
the space obtained by splitting the rational points of the circle
(Remark~\ref{R:Factors}). For a proof using the
Kechris--Pestov--Todorcevic correspondence see
\cite[\S5, arXiv v4]{GM-UltraHom19}.

Another example is Thompson's circular group $T$ acting on the
dyadic points $D_\circ$ of $\T$, with the corresponding permutation
topology. To extend a prescribed matching of two finite cycles,
partition the corresponding complementary arcs into standard dyadic
intervals. By successive bisections we can arrange that each pair of
corresponding arcs has the same number of pieces. Mapping the pieces
linearly in order gives an element of $T$, since all the slopes are
powers of two. As an abstract group $T$ is finitely generated
\cite[Lemma~5.2]{CFP96} and nonamenable. Indeed, all proper open
arcs with distinct dyadic endpoints would have equal measure for a
$T$-invariant probability on $\T$. Their common measure must be zero since
there are arbitrarily many disjoint such arcs, yet finitely many
cover $\T$.

In Subsection~\ref{AC} we deduce automatic continuity of
$\Aut(\Q_\circ)$ from the result of Rosendal and Solecki
\cite[Corollary~5]{RS} for its open point stabilizer
(Lemma~\ref{lem-automat}). Consequently, every action of the
\emph{discrete} group $\Aut(\Q_\circ)$ by homeomorphisms on a compact
metrizable space has a closed circularly ordered subsystem
(Corollary~\ref{metr-conv-int}). We also prove Roelcke precompactness
of the Polish group $\Aut(\Q_\circ)$
(Proposition~\ref{t:Rolelckeprecompact}) and apply a theorem of
Evans and Tsankov \cite{ET} to obtain Kazhdan's property~(T)
(Corollary~\ref{c:kazhdan}).

For discrete groups we show that convex intrinsic tameness is
equivalent to amenability (Theorem~\ref{t:discrete-conv-int-tame}).
Thus, for example, $T$
is conv-int-tame in the permutation topology but fails this property
in the discrete topology.

\sk
\section{Some generalizations of (extreme) amenability: ``releasing'' the fixed point} \label{Sec:gener}

In this chapter all compact $G$-systems and subsystems are nonempty
and Hausdorff, and the actions are jointly continuous. A subsystem
is a closed $G$-invariant subspace. A \emph{circularly ordered}
(in short, \emph{c-ordered}) $G$-system admits a $G$-invariant
circular order whose interval topology is the given topology
(Subsection~\ref{s:c}). Every closed subsystem inherits this
property. Indeed, the interval topology of the restricted order
is coarser than the subspace topology and the two coincide by
compactness and Proposition~\ref{Hausdorff}.

A compact affine $G$-system is a compact convex subset of a Hausdorff
locally convex space on which $G$ acts by affine homeomorphisms.
It is \emph{irreducible} if it has no proper compact convex subsystem.

Every minimal compact $G$-system is a factor of the universal minimal
$G$-system $M(G)$. Every irreducible compact affine $G$-system is an
affine factor of the universal irreducible affine $G$-system
$\mathrm{IA}(G)$. Recall that $G$ is extremely amenable (respectively,
amenable) iff $M(G)$ (respectively, $\mathrm{IA}(G)$) is trivial.

Write $P(Y)$ for the space of Radon probability measures on a compact
space $Y$, with its weak$^*$ topology. A $G$-system $Y$ is
\emph{strongly proximal} if the orbit closure of every $\mu\in P(Y)$
contains a point mass. For the universal minimal strongly proximal
$G$-system $B=M_{sp}(G)$, also called the \emph{Furstenberg boundary},
we have \cite{Gl-book,GM-MoreTame18}
\[
 M(G)\longrightarrow B\hookrightarrow P(B)
      \cong_{\rm aff}\mathrm{IA}(G).
\]
The first map is onto and the second is the Dirac embedding
$b\mapsto\delta_b$. More generally, if $Y$ is minimal and strongly
proximal, every subsystem of $P(Y)$ contains $\delta(Y)$.
Indeed, it contains a point mass by strong proximality and then all
point masses by minimality. Thus $\delta(Y)$ is the unique minimal
subsystem of $P(Y)$.

\begin{defin} \label{d:int-tame}
\cite{GM-MoreTame18,GM-UltraHom19}
\ben
\item A topological group $G$ is \emph{intrinsically tame} if $M(G)$
is tame. Equivalently, every compact $G$-system contains a tame
subsystem.
\item $G$ is \emph{intrinsically c-ordered} if $M(G)$ is a c-ordered
$G$-system.
\item $G$ is \emph{convexly intrinsically tame} if $\mathrm{IA}(G)$
is tame. Equivalently, every compact affine $G$-system contains a
tame subsystem.
\item $G$ is \emph{convexly intrinsically c-ordered} if every compact
affine $G$-system contains a c-ordered subsystem. In (3) and (4)
the subsystem need not be convex.
\item We abbreviate (1)--(4) by \emph{int-tame}, \emph{int-c-ord},
\emph{conv-int-tame} and \emph{conv-int-c-ord}, respectively.
\item We say that $G$ is \emph{metrically intrinsically tame}
(respectively, \emph{metrically intrinsically c-ordered}) if every
compact metrizable $G$-system contains a tame (respectively,
c-ordered) subsystem. We write \emph{metr-int-tame} and
\emph{metr-int-c-ord}. Restricting these two tests to compact
metrizable affine $G$-systems gives, respectively, the
\emph{metrically convexly intrinsically tame} and
\emph{metrically convexly intrinsically c-ordered} groups
(\emph{metr-conv-int-tame} and \emph{metr-conv-int-c-ord}).
\een
\end{defin}

For (1) take minimal subsystems and use Lemma~\ref{l:both}(1).
In (3) recall that $B$ is tame iff $P(B)$ is tame
\cite[Theorem~6.11]{GM-rose12}. Every compact affine
system contains an irreducible affine subsystem, an affine
factor of $P(B)$, hence tame if $B$ is tame (Lemma~\ref{l:both}(1)). Conversely, every subsystem of $P(B)$ contains
$\delta(B)$. Thus (3) is equivalent to tameness of $B$.

In (4) we must require that \emph{every} minimal strongly proximal
$G$-system $Y$ be c-ordered. Indeed, apply (4) to $P(Y)$ and
restrict the order to $\delta(Y)$. Conversely, the image of
$\delta(B)$ under the affine factor map above is minimal and
strongly proximal, since probability measures lift under compact
factor maps. This proves sufficiency.

Requiring $\mathrm{IA}(G)$ itself to be c-ordered would amount
to amenability. Indeed, for nonamenable $G$ the boundary $B$ is
infinite (a finite $B$ admits an invariant probability), and three point masses span a filled
triangle in $P(B)$. Deleting two points cannot disconnect this
triangle, whereas in a c-ordered space deleting two opposite points
of a four-point cycle separates the other two by open arcs.

\begin{remark} \label{r:diagrams} \
By Theorem~\ref{t:CoisWRN} every c-ordered compact $G$-system is tame.
Together with the subsystem characterizations above this gives
\[
\xymatrix@C=1.3em@R=1.2em{
 \text{extr. amenability}\ar@2{->}[d]\ar@2{->}[r]
 &\text{int-c-ord}\ar@2{->}[r]
 &\text{int-tame}\ar@2{->}[d]\ar@2{->}[r]
 &\text{metr-int-tame}\ar@2{->}[d]\\
 \text{amenability}\ar@2{->}[r]
 &\text{conv-int-c-ord}\ar@2{->}[r]
 &\text{conv-int-tame}\ar@2{->}[r]
 &\text{metr-conv-int-tame}.
}
\]
The missing vertical implication in the second column fails.
Let $A$ be the airplane Julia set and let $G=\operatorname{Homeo}_+(A)$.
By Duchesne and Tarocchi
\cite[Theorem~6.3, Corollaries~6.4--6.5 and Proposition~6.6]{DuchesneTarocchi26},
$M(G)$ is a split circle, every minimal $G$-system is strongly
proximal, and the dendrite $D_\infty$ is a minimal factor admitting
no $G$-invariant circular order. It follows that $G$ is int-c-ord
but fails even the metr-conv-int-c-ord condition. Indeed, every
subsystem of the compact metrizable affine system $P(D_\infty)$
contains the Dirac copy of $D_\infty$.
\end{remark}

\begin{examples} \label{r:oldEx} \
\ben
\item The Lie groups $\SL_n(\R)$, $n\geq 2$, are nonamenable and
conv-int-tame. Moreover, $\SL_2(\R)$ is conv-int-c-ord
\cite[Theorem~8.7(5) and the ensuing discussion]{GM-MoreTame18}.
None of these groups is int-tame.

Indeed, let $G=\SL_n(\R)$ and let $P$ be its upper triangular
subgroup. Since $P$ is solvable, every compact affine $G$-system
has a $P$-fixed point $v$. Then $Gv$ is a factor of the compact
flag manifold $G/P$. The Pl\"ucker maps embed $G/P$ equivariantly
into the product of the projective spaces of $\bigwedge^k\R^n$,
$1\leq k<n$. The projective actions are tame (see the discussion
following Remark~\ref{r:tri} and
\cite[Example~6.2(1)]{GM-MoreTame18}). Tameness is preserved under
restriction along a homomorphism, so Lemma~\ref{l:both}(1) applies.
For $n=2$ the action on $G/P=\mathbb{RP}^1$ preserves the circular
order and is doubly transitive. Thus the orbit map onto $Gv$ is
either constant or a homeomorphism.

To see nonamenability, a $G$-invariant probability on
$\mathbb{RP}^{n-1}$ would have to be the unique rotation-invariant
probability. The positive powers of
$\operatorname{diag}(e^{n-1},e^{-1},\ldots,e^{-1})$ send almost
every line for this measure to $[e_1]$ in the limit, contradicting
invariance.

To see why $G$ fails even metr-int-tameness, consider the distal
skew rotation $T(x,y)=(x+\alpha,y+2x+\alpha)$ of $\T^2$ with
$\alpha$ irrational (Remark~\ref{notTameF}(1)). The formula
$T^m(x,y)=(x+m\alpha,y+2mx+m^2\alpha)$ gives minimality by Weyl's
criterion and failure of equicontinuity by comparing $(0,0)$ and
$(1/(4m),0)$ at time $m$. Apply Corollary~\ref{Gl-Gen}.

Let $S$ be its suspension, obtained from $\T^2\times\R$ by
identifying $(z,t+1)$ with $(Tz,t)$. The translation flow $\phi_t$
on $S$ is minimal and $\phi_1$ induces $T$ on the zero section.
Define an action on $\mathbb{RP}^{n-1}\times S$ by
\[
 g([v],s)=\left([gv],\phi_{\log(\|gv\|/\|v\|)}s\right).
\]
The logarithm is independent of the representative $v$ and satisfies
the cocycle identity, so the action is well defined and continuous.
The matrices $\operatorname{diag}(e^t,e^{-t},1,\ldots,1)$ act on
the fiber over $[e_1]$ by all the translations $\phi_t$.
Every orbit closure therefore contains this fiber and, by
transitivity on the base, the whole space. The cyclic subgroup corresponding
to integer times leaves the zero section in this fiber invariant
and induces the original cascade. This proves non-tameness and
excludes even metr-int-tameness of $G$.

\item The Polish group $H_+(\T)$ is nonamenable and int-c-ord.
By Pestov's theorem \cite[Theorem~6.6]{Pest-old} its universal
minimal system is $\T$. As in (1), double transitivity implies that
every compact $H_+(\T)$-system contains a copy of $\T$ or a fixed
point. The only rotation-invariant probability on $\T$ is normalized
length, which is moved by a homeomorphism changing the length of
an arc.

\item The automorphism groups of the circular directed graphs
$\mathbf{S}(2)$ and $\mathbf{S}(3)$ are int-c-ord and hence int-tame.
Indeed, the models of their universal minimal systems given by
L.~Nguyen Van Th\'e \cite[\S\S7--8]{van-the} are split circles.
The directed relation determines the cyclic arrangement of the
sectors at each vertex and the linear order within each sector.
The induced homeomorphisms preserve the circular order and the two
sides at the split points.
\een
\end{examples}

\sk

Given a class $\mathbf{P}$ of compact $G$-systems, one can require
$M(G)$, respectively $\mathrm{IA}(G)$, to belong to $\mathbf{P}$.
If $\mathbf{P}$ is closed under factors, the condition on $M(G)$
is equivalent to the existence of a subsystem in $\mathbf{P}$ in
each compact $G$-system. Without this hypothesis the two conditions
can differ, as Remark~\ref{r:diagrams} shows. For the class of
metrizable systems the first condition simply means that $M(G)$
is metrizable.

Recall the inclusions (Lemma~\ref{l:ourclasses})
\[
 \mathrm{AP}\subseteq\mathrm{WAP}\subseteq\mathrm{HNS}
 \subseteq\mathrm{Tame}.
\]
For compact metrizable systems the dynamical BFT dichotomy
(Theorem~\ref{D-BFT}) singles out the last class by the structure
of the enveloping semigroup.

\begin{remark} \label{r:collapsing}
For the first three classes we have
\[
 \text{int-AP}=\text{int-WAP}=\text{int-HNS}
\]
and
\[
 \text{amenability}=\text{conv-int-AP}=\text{conv-int-WAP}
 =\text{conv-int-HNS}.
\]
Indeed, a minimal HNS system is nonsensitive and hence equicontinuous
by Proposition~\ref{p:minNS}. For the second assertion apply
Proposition~\ref{prop-fp}(1), (3), (4). A compact affine $G$-system
has a fixed point iff it contains a compact HNS subsystem,
equivalently, an equicontinuous one. In particular, if
$\mathrm{IA}(G)$ is HNS, irreducibility makes it a singleton.
Examples~\ref{r:oldEx} show that convex intrinsic tameness is a
strict generalization of amenability.
\end{remark}

\begin{lem} \label{denseHom} \
\ben
\item Let $\widehat G$ be the two-sided completion of a topological
group $G$. Then $G$ is int-tame (respectively, int-c-ord) iff
$\widehat G$ is int-tame (respectively, int-c-ord).
\item Let $h\colon G_1\to G_2$ be a continuous homomorphism with
dense image. If $G_1$ is int-tame (respectively, int-c-ord), then
so is $G_2$.
\een
\end{lem}

\begin{proof}
(1) Every continuous action of $G$ on a compact space $X$ extends
uniquely to $\widehat G$, since $H(X)$ with the compact-open
topology is two-sided complete (Exercise~\ref{e:co} and
Proposition~\ref{p:sup-compl-gr}(a)). By density the two groups
have the same closed invariant sets and equivariant continuous maps.
Hence $M(\widehat G)$ restricted to $G$ is a model of $M(G)$.
The enveloping semigroups coincide, so apply Theorem~\ref{t:EnvTame}.
For c-ordered $X$ use also that $H_+(X)$ is closed in $H(X)$
by Lemma~\ref{c-isclosed}.

(2) Compare \cite[Lemma~3.8]{GM-UltraHom19}. The topology induced on $h(G_1)$ by $G_2$ can be strictly
coarser than the quotient topology. Thus (1) alone does not suffice.
Write $G=G_1$, $H=G_2$, $X=M(G)$ and $Y=M(H)$. By density
$Y$ is minimal under $G$ acting through $h$. Thus we have a
continuous onto $G$-map $\pi\colon X\to Y$. If $X$ is tame, use
Lemma~\ref{l:both}(1), the equality $E(G,Y)=E(H,Y)$ and
Theorem~\ref{t:EnvTame}.

Now let $X$ be c-ordered. We cannot simply pass the order to a
factor (Remark~\ref{r:diagrams}). We will construct a c-ordered
minimal $H$-system $W$ mapping onto $Y$. We may assume $|Y|\geq 3$.

\smallskip
\noindent\emph{Step 1. Collapsing the arcs of constancy.}
Put $x\sim x'$ if $\pi$ is constant on $[x,x']$ or $[x',x]$.
This is a $G$-invariant equivalence relation with circularly convex
classes. For transitivity the two witnessing arcs intersect and
have the same image. They cannot cover $X$, so cutting outside
their union reduces the assertion to two intersecting linear intervals.
The relation is closed. Indeed, pairs with different images form
an open set. For inequivalent points with the same image choose a
point with a different image in each of the two open arcs between
them. Both witnesses persist for nearby pairs by continuity of
$\pi$ and Lemma~\ref{c-isclosed}.

Write $q\colon X\to L=X/{\sim}$ and $\pi=rq$. Order three distinct
classes by the order of their representatives. To vary a representative in
one class, cut at a representative of a second class. The first
class becomes an interval disjoint from the other two classes,
so the orientation is unchanged. Choosing one representative per class
gives the order axioms. The inverse image of the strict order under
$q^3$ consists of the positive triples with pairwise inequivalent
entries, an open set. Since $q^3$ is a quotient map, the order is
open. The interval and quotient topologies thus coincide by
compactness and Proposition~\ref{Hausdorff}. The induced $G$-action
is continuous, since $q$ is perfect and hence $\operatorname{id}_G\times q$ is a
quotient map.
The map $r\colon L\to Y$ is constant on no closed arc with distinct
endpoints. Otherwise the corresponding arc between representatives
in $X$ would be an arc of constancy for $\pi$.

\smallskip
\noindent\emph{Step 2. Limits of homeomorphisms.}
Suppose that $u_i\in H_+(L)$, $v_i\in H(Y)$ and
\[
 ru_i=v_i r,\qquad v_i\longrightarrow 1\quad\text{uniformly on }Y.
\]
We show that some subnet of $(u_i)$ converges uniformly to a
$u\in H_+(L)$ with $ru=r$. Pass to a subnet whose graphs converge
to $D$ in the compact Vietoris hyperspace of nonempty closed subsets
of $L\times L$. Both projections of $D$ are onto and $r(a)=r(b)$
whenever $(a,b)\in D$.

Suppose $(a,b),(a,c)\in D$ with $b\ne c$. On a common subnet
choose $s_i,t_i\to a$ with $u_i s_i\to b$ and $u_i t_i\to c$.
Indeed, the graphs eventually meet both prescribed neighborhoods
of the two pairs, and we direct the choices by shrinking these
neighborhoods and increasing the index. Cut away from $a$ and pass
to a subnet on which $s_i,t_i$ occur in a fixed order. Interchanging
the pairs if necessary, the arcs $[s_i,t_i]$ shrink to $a$, since
$a$ has a base of convex neighborhoods avoiding the cut. For each
$d\in(b,c)$ we eventually have $d\in(u_i s_i,u_i t_i)$ by
Lemma~\ref{c-isclosed}. Hence $u_i^{-1}d\to a$ and
\[
 r(d)=v_i r(u_i^{-1}d)\longrightarrow r(a).
\]
Thus $r$ is constant on $[b,c]$, contrary to Step~1, even when
$(b,c)$ is empty. Transposing the graphs and using $v_i^{-1}\to 1$
gives the same conclusion for the inverse relation.

Consequently $D$ is the graph of a homeomorphism $u$, by compactness.
The convergence is uniform. Indeed, for any open entourage $V$ of $L$
the open set $\{(s,t):(u(s),t)\in V\}$ contains $D$ and hence
eventually contains the graphs of $u_i$. Now $ru=r$ and
$u\in H_+(L)$ by (1).

\smallskip
\noindent\emph{Step 3. A finite group of rotations.}
By Step~2 with $v_i=1$ the group
\[
 K=\{u\in H_+(L):ru=r\}
\]
is compact. Equivariance of $r$ implies that $G$ normalizes $K$.
The action of $K$ is free. Indeed, if $k\in K$ fixes $a$, it acts
increasingly on the cut $L\setminus\{a\}$. If $kb>b$ in this order
then $k^n b\geq kb>b$ for every $n\geq 1$. This contradicts the
fact that every identity neighborhood in a compact group contains
a positive power of $k$ (take two powers in the same sufficiently
small translate). For $kb<b$ use $k^{-1}$.

Each orbit $C=Kx$ is compact and proper, since $r$ is nonconstant.
If $C$ were infinite, cutting at a point outside $C$ would give
$C$ a first and a last point. These are neighbors in its circular
order. Transitivity then gives each point of $C$ an immediate
predecessor and successor, making $C$ discrete, a contradiction.
By freeness $K$ is finite and acts on each orbit as the full group
of rotations of a finite cycle.

The space $W=L/K$ has a compatible circular order preserved by
the normalizer of $K$ in $H_+(L)$. For $m=|K|>1$ fix $a\in L$ and
let $k\in K$ send $a$ to the next point of $Ka$. The $m$ arcs
$[k^ja,k^{j+1}a)$ partition $L$ and are permuted cyclically by $k$.
Each orbit meets $[a,ka)$ exactly once. Circularize the linear order
of these representatives. On any finite union of orbits the list
of orbit names in circular order consists of the same block repeated
$m$ times. Thus a different starting point only cyclically shifts
the block, proving also invariance under the normalizer.
The preimage of the open arc from $A$ to $B$ in $W$ is the union,
over $s\in A$, of the open arcs from $s$ to the first point of $B$
following $s$. Thus the interval topology agrees with the compact
quotient topology. For $m=1$ take $W=L$.

\smallskip
\noindent\emph{Step 4. Extension to $H$.}
Since $\ker h$ acts on $L$ through $K$, we have an action of $h(G)$
on $W$ and an equivariant surjection $W\to Y$ induced by $r$.
Let $h(g_i)\to e$ in $H$. The translations on $Y$ converge uniformly
to the identity. By Step~2 every subnet of the translations by $g_i$
on $L$ has a further subnet converging uniformly to a member of $K$.
On $W$ this subnet converges uniformly to the identity by uniform
continuity and surjectivity of $L\to W$. Hence the original net on
$W$ converges uniformly to the identity.

This proves continuity of $h(G)\to H_+(W)$ for the subspace topology
on $h(G)$. By (1) the group $H_+(W)$ is two-sided complete, so the
homomorphism extends to $H$. The map $W\to Y$ remains equivariant
by density. As a factor of $X$, $W$ is $G$-minimal, hence $H$-minimal.
Since it maps onto $M(H)$ it is itself universal minimal. By uniqueness
\cite[Theorem~3.5]{Usp-comp}, $W\cong Y$ as $H$-systems.
Transporting the order to $Y$ completes the proof.
\end{proof}

For inverse limits of circularly ordered sets and spaces see
\cite[Lemmas~3.6 and~3.7]{GM-UltraHom19},
\cite[Lemma~3.1]{Me-C22} and \cite[Lemma~5.10]{Me-CircTop}.

\begin{lem} \label{invLimCirc}
Let $I$ be a nonempty directed poset and
$X_\infty=\underleftarrow{\lim}\,(X_i,f_{ij})$ the inverse limit
of c-ordered sets $(X_i,R_i)$ with c-order preserving bonding maps
$f_{ij}\colon X_j\to X_i$ for $i\leq j$. Write $a_i=p_i(a)$ for
the $i$-th coordinate of $a\in X_\infty$.
\ben
\item The rule
\[
 [a,b,c]_R\quad\Longleftrightarrow\quad
 [a_i,b_i,c_i]_{R_i}\ \text{for some }i\in I
\]
defines a circular order on $X_\infty$ and every projection
$p_i\colon X_\infty\to X_i$ is c-order preserving.
\item\label{invLimCircTop} If the $X_i$ are nonempty compact
c-ordered spaces and the bonding maps are continuous, then
$X_\infty$ with the inverse limit topology is a nonempty compact
c-ordered space.
\een
\end{lem}

\begin{proof}
(1) For a finite $F\subset X_\infty$ and $i\in I$ choose $k\geq i$
above one separating coordinate for each pair in $F$. Then $p_k$
separates $F$. Any two such coordinates give the same order on $F$,
as is seen at a common upper bound using Definition~\ref{c-ordMaps}(1).
Thus all four axioms of Definition~\ref{newC} follow by considering
at most four points. This also gives Definition~\ref{c-ordMaps}(1)
for $p_i$.

Suppose $a_i=b_i$ for $a\ne b$ and neither arc between $a$ and $b$
is mapped constantly by $p_i$. Choose $u\in(a,b)_R$ and $v\in(b,a)_R$
outside this fiber. Take $k\geq i$ separating $a,b,u,v$. Then
$u_k\in(a_k,b_k)_{R_k}$ and $v_k\in(b_k,a_k)_{R_k}$. Thus $f_{ik}$
has equal values at $a_k,b_k$ but is constant on neither arc
between them, contrary to Definition~\ref{c-ordMaps}(2).

(2) The compatibility equations define closed subsets of the compact
product with the finite intersection property. For finitely many
equations choose a point at a common upper stage and project it to
the indices involved. Thus $X_\infty$ is nonempty compact Hausdorff
even without surjectivity of the bonding maps.
For $u\ne v$ we have by definition
\[
 (u,v)_R=\bigcup_{i:\,u_i\ne v_i}
 p_i^{-1}\big((u_i,v_i)_{R_i}\big).
\]
Hence each open arc is open in the inverse limit topology.
For at least three points, Proposition~\ref{Hausdorff} and compactness
give equality of the two topologies. For at most two points both
are discrete.
\end{proof}

\sk
\section{Ultrahomogeneous actions on circularly ordered sets}
\label{Sec:main}

We recall the circular version of ultrahomogeneity.

\begin{defin}\label{d:circ-ultrahomogeneous}
An effective action of a group $G$ by c-order automorphisms of an
infinite c-ordered set $X$ is \emph{ultrahomogeneous} if every
c-order isomorphism between two finite subsets of $X$ is the
restriction of some $g\in G$. We call $X$ ultrahomogeneous if the
action of the full group $H_+(X)$ is ultrahomogeneous.
\end{defin}

\begin{lem} \label{lem;dense}
If $G$ acts ultrahomogeneously on an infinite c-ordered set $X$,
then $X$ is of dense type, i.e., $(a,b)_R\ne\varnothing$ whenever
$a\ne b$.
\end{lem}
\begin{proof}
Choose $[s,t,u]$ in $X$. Every bijection between two-point subsets
is a c-order isomorphism. Hence there exists $g\in G$ with $gs=a$
and $gu=b$. Then $gt\in(a,b)_R$.
\end{proof}

\begin{thm} \emph{(Pestov, private communication)} \label{t:ultrasPest}
Let $(X,\circ)$ be an infinite circularly ordered set.
If for every $z\in X$ the linearly ordered set
$(X\setminus\{z\},\leq_z)$ is ultrahomogeneous, then $(X,\circ)$
is ultrahomogeneous.
\end{thm}
\begin{proof}
Every order automorphism of the punctured cut at $z$ extends by
fixing $z$ to a c-order automorphism of $X$ (Remark~\ref{r:chech}).
In particular, homogeneity follows. To send $x$ to $y$, cut at
a third point and use ultrahomogeneity of that cut.

Given a c-order isomorphism $i\colon F_1\to F_2$ of nonempty
finite subsets, choose $x\in F_1$ and $r\in\Aut(X,\circ)$ taking
$x$ to $z=i(x)$. Then $i\circ r^{-1}$ fixes $z$ and preserves
$<_z$ on $r(F_1)\setminus\{z\}$. Extend it on the punctured cut
and fix $z$. Composing this extension with $r$ gives the desired
extension of $i$.
\end{proof}

\sk
For a closed subgroup $H$ of $G$ recall that the coverings
$\{V\xi:\xi\in G/H\}$, $V\in N_e(G)$, form a base of the right
uniformity $\mu_r(G/H)$ (Example~\ref{e:gr-unif},
Exercise~\ref{e:G/H}). Its Samuel compactification is
$\beta_G(G/H)$ by Theorem~\ref{t:G/H}.

\sk
The following result is a circular analog of Pestov's theorem.
Recall that $M(G)$ is a linearly ordered $G$-system iff $G$ is
extremely amenable, since the least point of a compact linearly
ordered $G$-system is fixed.

\begin{thm} \label{main-ultra}
Let a group $G$ act ultrahomogeneously on an infinite circularly
ordered set $X$. Then $G$, with the topology $\tau_p$ of pointwise
convergence on the discrete set $X$, is intrinsically c-ordered.
If $X$ is countable then $M(G)$ is metrizable.
\end{thm}
\begin{proof}
Fix $z\in X$ and let $H=St(z)$. This is a clopen subgroup of $G$.

\smallskip
\noindent\textbf{Claim.} The action of $H$ on the linearly ordered
set $(X\setminus\{z\},<_z)$ is ultrahomogeneous.

Indeed, $H$ preserves $<_z$ since it fixes $z$. Adjoining
$z\mapsto z$ to an isomorphism of two finite chains in the punctured
cut gives a c-order isomorphism by Remark~\ref{r:chech}.
An extension in $G$ of this isomorphism belongs to $H$.
The restricted action is effective, and its pointwise topology
coincides with the topology induced on $H$ by $G$, since $z$ is fixed.
Thus $H$ is extremely amenable by Pestov's theorem
\cite[Theorem~5.4]{Pest-old}.

By transitivity the map $gH\mapsto gz$ identifies the discrete
$G$-space $G/H$ with $X$. The right uniformity becomes the
uniformity $\mu_X$ with base $\{\{Vx:x\in X\}:V\in N_e(G)\}$.

Every minimal subsystem of $\beta_G(G/H)$ is a universal minimal
$G$-system \cite[Theorem~6.2.9]{Pe-nbook}. Indeed, in any minimal
compact $G$-system $Y$ choose an $H$-fixed point $y$. The $G$-map
$gH\mapsto gy$ extends over $\beta_G(G/H)$, and its restriction to
any minimal subsystem is onto $Y$. Since a closed subsystem of a
compact c-ordered $G$-system inherits the order, it suffices to show
that $\beta_G(G/H)$ is c-ordered.

We follow \cite[Theorem~4.3]{GM-UltraHom19} and
\cite[Theorem~5.11, arXiv v4]{Me-CircTop}.
Let $I=Cycl(X)$ consist of the finite injective cycles in $X$ of
length at least three, taken up to cyclic permutation. We identify
a cycle with its support. Thus $I$ is directed by inclusion, with
$F\cup D$ a common upper bound of $F,D\in I$. These supports are
cofinal among all finite subsets of $X$.

List $F=\{t_1,\ldots,t_m\}$ in cyclic order, with indices taken
modulo $m$. Consider the disjoint covering
\[
 cov_F=\big\{\{t_i\},(t_i,t_{i+1})_\circ:1\le i\le m\big\}.
\]
The intervals are nonempty by Lemma~\ref{lem;dense}. The $2m$ cells
in their cyclic order form a finite c-ordered set $X_F$. We identify
the singleton $\{t_i\}$ with $t_i$. The map
\begin{equation}\label{projection}
 \pi_F\colon X\to X_F,\qquad
 \pi_F(x)=
 \begin{cases}
 t_i &\text{if }x=t_i,\\
 (t_i,t_{i+1})_\circ &\text{if }x\in(t_i,t_{i+1})_\circ
 \end{cases}
\end{equation}
is onto and c-order preserving. Indeed, its fibers are convex blocks
and triples in distinct blocks retain their order
(Definition~\ref{c-ordMaps}).

\begin{lem} \label{Claim1}
The coverings $cov_F$, $F\in I$, form a base of the right uniformity
of $G/H=X$. This uniformity is precompact.
\end{lem}
\begin{proof}
The subgroups $V_F=St(F)=\bigcap_{t\in F}St(t)$ form a base
at $e$. Each fixes the cells of $cov_F$ setwise and is transitive
on each cell, since we can match any two of its points while fixing
$F$ pointwise. Thus $cov_F=\{V_Fx:x\in X\}$ is a finite orbit
partition.
\end{proof}

Give $X_F$ the discrete uniformity. For $F\subseteq D$ the
refinement $cov_D$ of $cov_F$ gives the bonding map
$f_{F,D}\colon X_D\to X_F$ taking each cell to the one containing
it. It groups consecutive cells into convex blocks, hence preserves
the c-order, and $f_{F,D}\pi_D=\pi_F$.
By Lemma~\ref{invLimCirc}(\ref{invLimCircTop}) the inverse limit
\[
 X_\infty=\underleftarrow{\lim}\,(X_F,f_{F,D})
          \subseteq\prod_{F\in I}X_F
\]
is a compact c-ordered space and its projections $q_F$ are c-order
preserving. For $u=(u_F)_{F\in I}\in X_\infty$ the clopen cylinders
$O_F(u)=q_F^{-1}(\{u_F\})$ form a neighborhood base by directedness.

\begin{lem} \label{l:Limit}
As compact $G$-spaces,
$\beta_G(G/H)=\widehat{G/H}\simeq X_\infty$.
If $X$ is countable, this compact space is metrizable.
\end{lem}
\begin{proof}
By Lemma~\ref{Claim1} the map $x\mapsto \pi_\infty(x)=(\pi_F(x))_{F\in I}$ is a uniform embedding. Its image is dense,
since $\pi_\infty(x)\in O_F(u)$ for every $x$ in the cell $u_F$.
A support containing a given triple witnesses its order. Thus
$X_\infty$ is the completion of $G/H$ and, by precompactness,
also its Samuel compactification. By Theorem~\ref{t:G/H} the
action extends continuously to $X_\infty$. By density
$(gu)_{gF}=g(u_F)$, where $g$ carries cells of $cov_F$ to cells
of $cov_{gF}$. Hence a coordinate witnessing a positive triple
is carried to one witnessing its image. For countable $X$ there
are only countably many finite supports, giving metrizability.
\end{proof}

This proves Theorem~\ref{main-ultra}, since $M(G)$ is isomorphic
to a minimal subsystem of $X_\infty$. Observe also that $G$ is
nonarchimedean, being a topological subgroup of the symmetric group
$S_X$. For countable $X$ it is separable and metrizable.
\end{proof}

\begin{remark} \label{r:minimZ}
The compact $G$-space $X_\infty$ is not minimal. Identifying $X$
with $\pi_\infty(X)$, we have
\[
 M(G,\tau_p)\cong Z:=X_\infty\setminus X.
\]
In fact, $Z$ is the unique minimal subsystem
(Theorem~\ref{thm;ep}(1), see also
\cite[Theorem~4.9, arXiv v4]{GM-UltraHom19}).
\end{remark}

\sk
Let $\T=\R/\Z$ and let $q\colon\R\to\T$ be the canonical projection.
Put $\Q_\circ=q(\Q)$ and $D_\circ=q(D)$, where $D=\Z[1/2]$ is the
set of dyadic rationals. Denote by $H_+(\T)$ the group of all c-order
preserving homeomorphisms of the circle.

\begin{cor} \label{c:examples}
The following topological groups are intrinsically circularly ordered,
hence also intrinsically tame and convexly intrinsically tame.
\ben
\item The Polish group $G=\Aut(\Q_\circ)$ with the pointwise topology.
Furthermore, $M(G)$ is metrizable.
\item Thompson's circular group $T$ with the pointwise topology on
$D_\circ$. Here also $M(T,\tau_p)$ is metrizable.
\item The non-Polish group $(H_+(\T),\tau_p)$, where $\tau_p$ is the
topology of pointwise convergence on the discrete set $\T$.
\item The Polish group $H_+(\T)$ in the compact-open topology.
\een
\end{cor}
\begin{proof}
(1) Every punctured cut of $\Q_\circ$ is isomorphic to $(\Q,<)$.
Apply Theorems~\ref{t:ultrasPest} and~\ref{main-ultra}. The group
is closed in the permutation group since a failure to preserve
the order is witnessed on a triple.

(2) The dyadic interpolation in the introduction gives
ultrahomogeneity on $D_\circ$, hence density in $\Aut(D_\circ)$.
Apply Theorem~\ref{main-ultra}.

(3) Rotations and increasing piecewise linear interpolation on a
punctured cut give ultrahomogeneity. The orbit map onto the
uncountable discrete space $\T$ shows that $(H_+(\T),\tau_p)$
is not separable.

(4) The identity homomorphism from (3) to (4) is continuous,
since fixing a finite circular partition of mesh $<\varepsilon$
moves every point by less than $\varepsilon$. Apply
Lemma~\ref{denseHom}(2). In fact $M(H_+(\T))=\T$
\cite[Theorem~6.6]{Pest-old}. For tameness see
Remark~\ref{r:diagrams}.
\end{proof}

\begin{remark} \label{R:Factors}
For $G=\Aut(\Q_\circ)$ we have
\[
 \beta_G\Q_\circ\cong\operatorname{trip}(\T;\Q_\circ),\qquad
 M(G)\cong\Sp(\T;\Q_\circ).
\]
See \cite[Fact~5.14]{Me-CircTop}, \cite[Fact~3.7]{Me-KeyCirc}
and, for the description of $M(G)$ by compatible linear orders,
\cite[Theorem~5.2, arXiv v4]{GM-UltraHom19}.
To obtain $K=\operatorname{trip}(\T;\Q_\circ)$ replace each
$q\in\Q_\circ$ by three consecutive points $q^-,q,q^+$.
Equivalently, collapse the triples over the irrational points in
the compact circular lexicographic product
$\T\otimes_c\{-1,0,1\}$ \cite[Proposition~5.4]{Me-CircTop}.
This gives a compact space since open arcs lift to open arcs.

For $F\in Cycl(\Q_\circ)$ the isolated middle points of $F$ and
the intervening arcs form a clopen partition of $K$ extending
$cov_F$. The resulting maps to $X_F$ are compatible and separate
points, using rational endpoints for distinct base points and a
support containing $q$ for the triple over $q$. Thus $K$ embeds
in $X_\infty$ preserving the order. Its image contains the dense copy of
$\Q_\circ$, so the embedding is onto. Each $g\in G$ extends uniquely
to $\T$ by Dedekind cuts and sends $q^\pm$ to $(gq)^\pm$ on $K$,
giving equivariance. Deleting the middle points gives the split
circle (Lemma~\ref{c-doubling} and Remark~\ref{r:minimZ}).

The canonical map $\Sp(\T;\Q_\circ)\to\T$ is the only nontrivial
proper factor map of $M(G)$ up to equivalence
\cite[Remark~5.3]{GM-UltraHom19}, \cite[Lemma~3.11(a)]{Me-KeyCirc}.
For the general case see Corollary~\ref{c:circular-minimal-factors}
below.
\end{remark}

\begin{remark}\label{r:thompson-dyadic}
Thompson's group $F$ acts ultrahomogeneously on the linearly
ordered set $D\cap(0,1)$. Indeed, adjoin the fixed endpoints $0,1$
to the two finite chains and apply \cite[Lemma~4.2]{CFP96}.
Hence $F$ with this pointwise topology is extremely amenable by
Pestov's theorem. In the discrete topology $F$ is nonamenable
\cite{OpenAI-F26}. See also \cite[Theorem~0.1]{KimLodha26}
and \cite[Theorem~1]{Juschenko26}.
As observed by G.~Golan, the same dyadic interpolation gives
ultrahomogeneity of the action of $T$ on $D/\Z$.
\end{remark}

\sk

Return to $X_\infty$ of Theorem~\ref{main-ultra}.
A singleton coordinate $u_F=\{x\}$ forces the same singleton at
every refinement, hence $u=x$. Thus $X$ consists precisely of the
isolated points, by density. The remainder $Z$ is closed, invariant
and nonempty since $X$ is infinite and discrete.

For $u\in Z$ and $F=\{t_1,\ldots,t_m\}\in I$ we necessarily have
$u_F=(t_i,t_{i+1})_\circ$ for some $i$. In this case
\begin{equation}\label{eq:nbd}
 O_F(u)=q_F^{-1}(\{u_F\})=(t_i,t_{i+1})_\infty .
\end{equation}
Indeed, the coordinate $F$ witnesses the required triple for every
point of $O_F(u)$. Conversely, a point strictly between these
endpoints cannot project to either singleton. Since $q_F$ is
c-order preserving it must project to the intervening cell.

For $x\in X$ define $x^-,x^+\in X_\infty$ on the cofinal family
of supports containing $x=t_i$ by
\[
 (x^-)_F=(t_{i-1},t_i)_\circ,\qquad
 (x^+)_F=(t_i,t_{i+1})_\circ .
\]
These choices are compatible under refinement and hence determine
unique threads in $Z$. They are the immediate predecessor and
successor of $x$ in $X_\infty$. Indeed, the preceding gaps at $x$
form a neighborhood base of $x^-$ by~\eqref{eq:nbd}, so any point
strictly between $x^-$ and $x$ would belong to every neighborhood of
$x^-$. The proof for $x^+$ is similar. By taking supports with
intermediate points between distinct $x,y$ in both directions we
see that their two pairs of threads are disjoint. Thus the sets
$X^-=\{x^-:x\in X\}$, $X$ and $X^+=\{x^+:x\in X\}$ are pairwise
disjoint. Put $X^*=X^-\cup X\cup X^+$. Every relative gap cylinder
in $Z$ contains the two copies of every interior point of the
corresponding gap in $X$. In particular, $Z$ is infinite and has
no isolated points.

\sk

\begin{defin}\label{d:extreme-proximality} \cite{Gl-book}
	A compact $G$-system $Z$ is called
		{\em extremely proximal}
		if $Z$ is infinite and for every nonempty closed subset $A \subset Z$ with $A \not= Z$, there is a net
		$g_\al$ in $G$ and a point $z \in Z$, such that, in the space $2^Z$ of closed subsets of $Z$ equipped with the
		Vietoris topology, $\lim g_\al A = \{z\}$.
\end{defin}

For nonempty closed sets convergence to $\{z\}$ in the Vietoris
topology means eventual containment in every neighborhood of $z$.
In a minimal extremely proximal system every nonempty proper closed
set can therefore be sent into any prescribed nonempty open set,
by following a compression with a suitable translation.

By Glasner \cite[Ch.~VII, Proposition~3.5]{Gl-book} a group admitting
such an action contains a free subgroup on two generators.
Indeed, choose four pairwise disjoint nonempty open sets
$A_-,A_+,B_-,B_+$ missing some point $z$. Take $g,h\in G$ with
$g(Z\setminus A_-)\subseteq A_+$ and $h(Z\setminus B_-)\subseteq B_+$.
Then $g^{-1}(Z\setminus A_+)\subseteq A_-$ and similarly for $h^{-1}$.
Every nonempty reduced word in these generators moves
$z$ into the set corresponding to its first letter.

\sk
\begin{thm} \label{thm;ep}
Let $G$ act ultrahomogeneously on an infinite circularly ordered
set $X$. For the action of $(G,\tau_p)$ on $Z=X_\infty\setminus X$
the following hold.
\begin{enumerate}
\item $Z$ is minimal,
hence $M(G,\tau_p)\cong X_\infty\setminus X$.
\item $Z$ is extremely proximal.
	\end{enumerate}
\end{thm}

\begin{proof}
(1) Let $v\in Z$. By~\eqref{eq:nbd} we have $v\in(a,b)_\infty$
for some $a,b\in X$. Given a basic relatively open set
$(s,t)_\infty\cap Z$ with $s,t\in X$, take $g\in G$ with $ga=s$
and $gb=t$. Then $gv\in(s,t)_\infty\cap Z$. Thus $Z$ is minimal.
Any closed invariant subset of $X_\infty$ meeting $X$ contains the
dense orbit $X$. Hence $Z$ is the unique minimal subsystem, and the
proof of Theorem~\ref{main-ultra} gives the assertion about $M(G,\tau_p)$.

(2) Let $\varnothing\ne A\subsetneq Z$ be closed. By~\eqref{eq:nbd}
there are distinct $a,b\in X$ such that
\[
 (b,a)_\infty\cap Z\subseteq Z\setminus A.
\]
Hence $A\subseteq[a,b]_\infty$. Given a nonempty relatively open
$U\subseteq Z$, choose a basic relative cylinder
$(s,t)_\infty\cap Z\subseteq U$. By Lemma~\ref{lem;dense} choose
$c,d\in X$ so that $s,c,d,t$ occur in this cyclic order. Take
$g\in G$ with $ga=c$ and $gb=d$. Then
\[
 gA\subseteq[c,d]_\infty\cap Z\subseteq U.
\]
Directing the neighborhoods of any fixed point of $Z$ by reverse
inclusion gives the required net.
\end{proof}

Also $Z$ is strongly proximal. Given $\mu\in P(Z)$ and
$\varepsilon>0$, choose a nonempty open $V$ with
$\mu(V)<\varepsilon$ using arbitrarily many disjoint open sets.
For every neighborhood $U$ of $z\in Z$, extreme proximality gives
$g(Z\setminus V)\subseteq U$, so $(g\mu)(U)>1-\varepsilon$.
As $U$ shrinks to $z$ and $\varepsilon$ decreases to zero these
measures converge to $\delta_z$. By universality of $Z$ we obtain
\[
 M_{sp}(G,\tau_p)\cong Z,\qquad
 \mathrm{IA}(G,\tau_p)\cong_{\rm aff}P(Z).
\]
Moreover, $G$ contains a free subgroup on two generators by the
observation following Definition~\ref{d:extreme-proximality}.
See \cite[Theorem~4.9, arXiv v4]{GM-UltraHom19}.

\begin{remark}\label{r:ordered-compactifications}
For a discrete linearly or circularly ordered set $X$ the analogous
construction gives a proper ordered $G$-compactification for every
subgroup $G\subseteq\Aut(X)$ with the pointwise topology
\cite[Theorems~3.2 and~3.6]{Me-C22},
\cite[Theorems~5.11 and~5.12]{Me-CircTop}.
One omits empty intervals from the partitions.
In the ultrahomogeneous case the orbit description of the cells
gives maximality. For the rational orders and dense subgroups see
\cite[Examples~5.4(b),(c)]{Me-MaxEqComp}. For the circular case
see also Sorin \cite[\S3, Lemma~1 and Proposition~1]{SorinCirc26}.
\end{remark}

\begin{exer}\label{ex:circ-metrizable}
Under the assumptions of Theorem~\ref{main-ultra} prove the equivalence
of countability of $X$, metrizability of $\beta_G X$ and metrizability
of $M(G)$.
\end{exer}
\sk
\nt\textbf{The six compactifications.}
For the full automorphism group of the rational circle the
classification is given in \cite[Lemma~3.11]{Me-KeyCirc}.
In the general case G.B.~Sorin \cite[Theorem~3]{SorinCirc26}
obtained the three proper compactifications (1)--(3) below and
proved their exhaustiveness under an additional assumption on gap
stabilizers. We show that this assumption can be omitted.

\begin{thm}\label{t:six-circular} \AIproofmark[OpenAI Codex]
Let $G$ act ultrahomogeneously on an infinite c-ordered set $X$.
Give $X$ the discrete topology and $G$ the pointwise topology $\tau_p$.
Up to equivalence there are exactly six injective
$G$-compactifications of $X$.\index[t]{compactification!of a circularly ordered set}
They are obtained from $X_\infty=\beta_G X$ as follows.
\ben
\item Keep $X_\infty$ unchanged.
\item Identify $x^-$ with $x^+$ for every $x\in X$.
\item Collapse $Z=X_\infty\setminus X$ to a point.
\item Identify $x$ with $x^-$ for every $x\in X$.
\item Identify $x$ with $x^+$ for every $x\in X$.
\item Collapse each triple $x^-,x,x^+$ to a point.
\een
Precisely (1)--(3) are proper.
\end{thm}
\begin{proof}
By maximality of $X_\infty$ it suffices to classify the closed
$G$-invariant equivalence relations $E$ on $X_\infty$ restricting
to equality on $X$. Indeed, the quotient maps give the required
compactifications and their kernels determine them up to equivalence.

Suppose $uEv$, where $u\ne v$ and no triple $x^-,x,x^+$
contains both points. Each of
the two open arcs between $u$ and $v$ contains at least two points
of $X$. Indeed, an arc missing $X$ is empty by density, and two
points of $Z$ are separated in both directions by points of $X$
at any coordinate distinguishing them. Thus adjacent points are
of the form $x^-,x$ or $x,x^+$. An arc meeting $X$ only in $x$
must therefore have endpoints $x^-,x^+$.

Enclose $u,v$ in disjoint open arcs with four distinct endpoints
in $X$. In any two prescribed nonempty relatively open subsets of
$Z$ we can fit the traces of two such arcs, by~\eqref{eq:nbd} and
the absence of isolated points in $Z$. Matching the four endpoints
in cyclic order shows that $\overline{G(u,v)}$ contains $Z\times Z$.
Hence all points of $Z$ are equivalent. If this class met $X$, it
would contain $X$ by transitivity, contrary to injectivity. This
gives the one-point compactification (3).

Otherwise all identifications are within triples. Transitivity
forces the same partition on each triple,
giving the five other cases. Each relation is closed. Indeed,
wherever $q_F(u)\ne q_F(v)$ only finitely many related pairs
occur, since $q_F$ is constant on triples over $x\notin F$.
These clopen sets cover the complement of the diagonal. In (1)--(3) the points of $X$ remain isolated, while
in (4)--(6) each is identified with a limit point of $X\setminus\{x\}$.
\end{proof}

\begin{cor}\label{c:circular-minimal-factors}
Under the assumptions of Theorem~\ref{t:six-circular} the only
nontrivial proper factor of $M(G)=Z$ is obtained by identifying
$x^-$ with $x^+$ for every $x\in X$. Every minimal compact
$G$-system is c-ordered. In particular, $G$ is conv-int-c-ord.
\end{cor}
\begin{proof}
Adjoin the diagonal of $X_\infty$ to the kernel of a factor map
on $Z$. The resulting closed invariant equivalence relation gives
one of (1)--(3). In (2) the pairs are adjacent in $Z$, so the
quotient inherits the circular order as in the proof of
Lemma~\ref{denseHom}(2). Now every minimal system is a factor of
$Z$ and every compact affine system contains a minimal subsystem.
\end{proof}

\smallskip
\nt\textbf{Stabilizers of gaps.}
Keep the assumptions of Theorem~\ref{t:six-circular}.
A \emph{gap}\index[t]{gap of a circular order} $u$ of $X$ is a
linear order $<_u$ on $X$ without first or last element inducing
the given circular order. It determines a point of $X_\infty$ by
choosing, at each finite support, the arc from its last to its first
element in this order. Write $G_u$ for the subgroup preserving $<_u$.
G.B.~Sorin asked whether $G_u$ acts ultrahomogeneously on $(X,<_u)$
for every gap $u$, first for the full group
\cite[p.~194, after Proposition~8]{SorinCirc25} and then for an
arbitrary ultrahomogeneous action \cite[Question~1]{SorinCirc26}
(\emph{ultratransitive} in his terminology).

\begin{remark}\label{r:gap-full} \AIproofmark[OpenAI Codex]
For the full group $G=H_+(X)=\Aut(X)$ the answer is affirmative.
Indeed, $G_u=\Aut(X,<_u)$. Given two increasing $n$-tuples in
$(X,<_u)$, choose $a,b\in X$ enclosing both strictly in this order.
By circular ultrahomogeneity match the tuples by an element of $G$
fixing $a,b$. Its restriction to $(a,b)$ is increasing for $<_u$.
Extending it by the identity elsewhere gives the required element
of $G_u$. Compare the pasting
argument in \cite[Theorem~1]{SorinCirc25}.

The same proof works for Thompson's group $T$ on $D_\circ$
\cite[Example~2]{SorinCirc26}. Indeed, the endpoints $a,b$ are
dyadic, so pasting with the identity introduces only dyadic
breakpoints and preserves the condition on the slopes
(see also \cite[\S2.1]{Chaudkhari21}).
\end{remark}

\begin{example}\label{ex:gap-trivial} \AIproofmark[OpenAI Codex]
For arbitrary subgroups the answer is negative even on the rational
circle. There is a countable dense subgroup $G$ of $\Aut(\Q_\circ)$
acting ultrahomogeneously on $\Q_\circ$ such that $G_u=\{e\}$
for all but countably many gaps $u$.
\end{example}
\begin{proof}
The orientation-preserving real analytic diffeomorphisms of $\T$
act ultrahomogeneously. Indeed, for a finite $F\subset\T$ the maps
\[
 t\longmapsto t+s\prod_{a\in F}\sin^2\pi(t-a)\pmod 1
\]
are such diffeomorphisms for sufficiently small $|s|$, since the
derivative is positive. They fix $F$ and move each $t\notin F$
through a neighborhood of $t$. Thus each orbit of the pointwise
stabilizer in a complementary arc is open, so the arc is a single
orbit by connectedness. Starting with rotations we can now match
finite cycles one point at a time. For related analytic interpolation
results see M.R.~Burke \cite{Burke22}.

Start with $X_0=\Q_\circ$ and $G_0=\{e\}$. At stage $n$ choose
one such extension of each c-order isomorphism between finite
subsets of $X_n$. Let $G_{n+1}$ be the group generated by these
extensions and $G_n$, and put $X_{n+1}=G_{n+1}X_n$.
All these sets are countable. Then $G=\bigcup_n G_n$ acts
ultrahomogeneously on the countable dense set $X=\bigcup_n X_n$,
so its restriction is dense in $\Aut(X)$ for the pointwise topology on the discrete set $X$.

By Dedekind cuts the gaps of $X$ correspond equivariantly to
the points of $\T\setminus X$. Every nonidentity element of $G$ has only
finitely many fixed points on $\T$ by analyticity and compactness.
Outside their countable union the gap stabilizers are trivial.
Finally, cutting at a point and applying Cantor's theorem gives a
c-order isomorphism
$X\to\Q_\circ$ carrying this example to the rational circle.
\end{proof}

\begin{exer}\label{ex:four-circle-orbits}
Let $G=\Aut(\Q_\circ)$ have the pointwise topology $\tau_p$.
Show that the action on $\beta_G\Q_\circ$ has exactly four orbits
\[
 \Q_\circ,\qquad \Q_\circ^-,\qquad \Q_\circ^+,\qquad
 \T\setminus\Q_\circ .
\]
Show that every point stabilizer in this action is a maximal proper
subgroup of $G$. Compare \cite[Lemmas~3.8 and~3.9]{Me-KeyCirc}.
\end{exer}

\begin{exer}\label{ex:circle-two-topologies}
For $G=\Aut(\Q_\circ)$ fix $q\in\Q_\circ$ and put $H=G_q$.
Let $\tau_c$ be the topology induced by the compact-open topology
of $H_+(\T)$ via the extension in Remark~\ref{R:Factors}.
Prove that $\tau_c\subsetneq\tau_p$ and that the quotient
topologies on $G/H=\Q_\circ$ for $\tau_p$ and $\tau_c$ are,
respectively, the discrete topology and the usual circle subspace
topology. Deduce that $H$ is extremely amenable but is not
\emph{co-minimal}\index[t]{co-minimal subgroup} in $(G,\tau_p)$.
A subgroup is co-minimal if every coarser Hausdorff group topology
induces the original quotient topology on the coset space.
\end{exer}

\subsection{Automatic continuity and metric intrinsic c-orderability}\label{AC}

\begin{lem} \label{lem-automat}
	The Polish group $\Aut(\Q_{\circ})$ has the automatic continuity property. That is, every group homomorphism $h\colon  \Aut(\Q_{\circ}) \to G$ to a separable
	topological group $G$ is continuous.
\end{lem}
\begin{proof}
Fix $q\in\Q_\circ$. Restriction to the punctured cut identifies the
open subgroup $G_q$ of $G=\Aut(\Q_\circ)$ topologically with
$\Aut(\Q_<)$. Indeed, every increasing automorphism of this cut
extends by fixing $q$, and both maps respect pointwise convergence.
By Rosendal and Solecki \cite[Corollary~5]{RS} every homomorphism
from $G$ to a separable group is continuous on the open subgroup
$G_q$, hence continuous on $G$.
\end{proof}

\begin{cor} \label{metr-conv-int}
Every action of $G=\Aut(\Q_\circ)$ by homeomorphisms on a compact
metrizable space admits a closed c-ordered $G$-subsystem. Thus the
discrete group $\Aut(\Q_\circ)$ is metrically intrinsically
c-ordered.
\end{cor}
\begin{proof}
For compact metrizable $K$, embedding $K$ in the Hilbert cube
embeds $H(K)$ in the second countable space $C(K,[0,1])^\N$.
Hence the action homomorphism $G\to H(K)$ is continuous for
$\tau_p$ by Lemma~\ref{lem-automat}. Apply
Corollary~\ref{c:circular-minimal-factors}.
\end{proof}

\sk

\subsection{Roelcke precompactness and Kazhdan's property (T)}

\begin{prop}\label{pr:RP}\label{t:Rolelckeprecompact}
Let $G$ act ultrahomogeneously on a linearly or circularly ordered
set $X$. Then $(G,\tau_p)$ is Roelcke precompact.
In particular, the Polish group $(\Aut(\Q_\circ),\tau_p)$ is
Roelcke precompact.
\end{prop}
\begin{proof}
Let $\bar a$ enumerate a finite subset of $X$ and let $U$ be its
pointwise stabilizer. For $g\in G$ record the equalities and all
linear, respectively circular, order relations among the entries of
$(\bar a,g\bar a)$. There are only finitely many possibilities.

If $g,h$ give the same relations, the map fixing $\bar a$ and taking
$g\bar a$ to $h\bar a$ is a well-defined order isomorphism of finite
subsets. Extend it to $u\in U$. Then $h^{-1}ug\in U$, hence
$UgU=UhU$. Conversely, the relations are constant on each double
coset. Thus $U\backslash G/U$ is finite. Since these subgroups $U$
form a neighborhood base at $e$, the assertion follows.
Compare the proof of \cite[Theorem~5.2]{RosendalBergman09}.

The action of $\Aut(\Q_\circ)$ on $\Q_\circ$ is ultrahomogeneous
by the proof of Corollary~\ref{c:examples}(1).
\end{proof}

\begin{cor} \label{c:kazhdan}
The Polish group $(\Aut(\Q_\circ),\tau_p)$ has Kazhdan's property~(T).
\end{cor}
\begin{proof}
The pointwise stabilizers of finite sets form a neighborhood base
at the identity, so the group is non-archimedean. By
Proposition~\ref{pr:RP} it is Roelcke precompact. Now apply the
theorem of Evans and Tsankov~\cite[Theorem~1.1]{ET}.
\end{proof}

Here the topology is essential. The discrete group
$G=\Aut(\Q_\circ)$ is uncountable, since even a point stabilizer
admits independent choices of order automorphisms on infinitely
many disjoint intervals. Every discrete group $L$ with property~(T) is
finitely generated. Indeed, for a finite Kazhdan set $S$ the
representation on $\ell^2(L/\langle S\rangle)$ has an $S$-fixed
unit vector, hence a nonzero invariant vector. Thus $\langle S\rangle$
has finite index. Also, a discrete Roelcke precompact group is finite.

\begin{remark}\label{r:rational-circle-OB}
By Rosendal \cite[Theorem~7.1]{RosendalBergman09} the Polish group
$G=\Aut(\Q_\circ)$ has strong uncountable cofinality. Hence $G$ has
property (OB). Indeed, in any continuous isometric action on a metric
space, apply strong uncountable cofinality to the increasing symmetric
sets $\{g\in G:d(gx,x)\leq n\}$, $n\in\N$. Some finite power of one
of them is $G$, so the orbit of $x$ is bounded.
By \cite[Definition~1.29 and Proposition~1.30]{12RosendalBounded}
this implies property (ACR), i.e., every continuous affine action
of $G$ on a separable reflexive Banach space has a fixed point.
\end{remark}

\sk
\begin{samepage}
\noindent\textbf{Some perspectives and questions}

\subsection{Convex intrinsic tameness of discrete groups}

The groups $\SL_n(\R)$, $n\geq 2$, and $H_+(\T)$ are nonamenable
and conv-int-tame in their usual topologies (Examples~\ref{r:oldEx}).
In \cite[Question~7.1, arXiv v4]{GM-UltraHom19} we asked whether
a nonamenable \emph{discrete} group can be convexly intrinsically
tame. The following theorem gives a negative answer without any
restriction on the cardinality of the group.
\end{samepage}

\begin{thm}\label{t:discrete-conv-int-tame}\label{ourQ}
\AItheoremhead[OpenAI Codex]
For a discrete group $G$ the following are equivalent.
\ben
\item $G$ is amenable.
\item $G$ is convexly intrinsically tame.
\item The universal minimal strongly proximal $G$-system $M_{sp}(G)$ is tame.
\een
\end{thm}

\begin{proof}
By the discussion following Definition~\ref{d:int-tame}, (2) and
(3) are equivalent. Amenability makes $B=M_{sp}(G)$ a singleton.
To prove that (3) implies (1) we use the following observation.

\smallskip
\noindent\textit{Claim. A tame minimal compact $G$-system $K$ which is extremally
disconnected is finite.}

Suppose $K$ is infinite. It has no isolated points. Otherwise every orbit meets
an open singleton, making $K$ discrete and hence finite.
Choose pairwise disjoint nonempty open sets $U_1,U_2,\ldots$ by
repeatedly splitting a nonempty open set into two disjoint nonempty
open subsets and continuing in one of them. Fix $x_0\in K$ and
choose $g_j\in G$ with $g_jx_0\in U_j$.

Enumerate the nonempty finite binary words $s=(s_1,\ldots,s_m)$.
Inductively choose nonempty open sets $W_s$ with pairwise disjoint
closures such that
\[
 x_0\notin\overline{W_s}\subset V_m:=\bigcap_{j=1}^m g_j^{-1}U_j,
 \qquad m=|s|.
\]
Removing the finitely many preceding closures from $V_m$ leaves
a neighborhood of $x_0$. It contains a point other than $x_0$,
so regularity gives $W_s$.

The sets $g_jW_s$, $1\leq j\leq |s|$, are pairwise disjoint as
$(s,j)$ varies. For different $j$ they lie in disjoint $U_j$, and
for the same $j$ we use injectivity of $g_j$.
For $i=0,1$ let $O_i$ be the union of those $g_jW_s$ for which
$s_j=i$. By extremal disconnectedness the closure $A=\overline{O_1}$
is open, and it misses $O_0$ since $O_0$ is open. Hence
$f=\ch_A\in C(K)$ and
\[
 (fg_j)(y)=f(g_jy)=s_j
 \qquad (y\in W_s,\ 1\leq j\leq |s|).
\]
Thus $(fg_j)_{j\geq 1}$ is independent. For disjoint finite
$P,M\subset\N$ take a word $s$ with zeros on $P$ and ones on $M$.
Every $y\in W_s$ works with $a=1/3$, $b=2/3$ in
Definition~\ref{d:ind}. The claim follows from
Definition~\ref{d:tameF} and Theorem~\ref{t:tame-f}.

\smallskip
For a discrete group $G$ the Furstenberg boundary $B$ is extremally
disconnected by Breuillard, Kalantar, Kennedy and Ozawa
\cite[Proposition~2.4]{BKKO17}. Here is a short proof.
Extend an orbit map to $\pi\colon\beta G\to B$ and take a
$G$-map $b\colon B\to P(\beta G)$ by restricting an affine
$G$-map from $P(B)=\mathrm{IA}(G)$ onto an irreducible affine
subsystem of $P(\beta G)$. Then $\pi_*b(y)=\delta_y$ for every $y$.
Indeed, a net sending $(\delta_y+\pi_*b(y))/2$ to a point mass
$\delta_z$ sends both summands to $\delta_z$ by extremality and
compactness. Thus $\pi_*b(z)=\delta_z$ and minimality gives the
assertion. For open $U\subset B$ the set
$C=\overline{G\cap\pi^{-1}(U)}$ is clopen in $\beta G$ and
$\pi^{-1}(U)\subseteq C\subseteq\pi^{-1}(\overline U)$.
The continuous function $y\mapsto b(y)(C)$ is $1$ on $U$ and
$0$ off $\overline U$, hence equals $\ch_{\overline U}$. Thus $\overline U$ is open.

If $B$ is tame, the claim shows that $B$ is finite. Its uniform
probability measure is invariant and therefore, by strong proximality,
a point mass. Thus $\mathrm{IA}(G)=P(B)$ is a singleton and $G$ is amenable.
\end{proof}

For example, the discrete group $\Aut(\Q_\circ)$ is metr-int-c-ord
by Corollary~\ref{metr-conv-int}, but it is not conv-int-tame.
Indeed, it contains a copy of the nonamenable group $T$, since
$D_\circ$ and $\Q_\circ$ are isomorphic as c-ordered sets.

\subsection{Topological subgroups of $S_{\infty}$}

\begin{problem} \label{pr:Polish-intrinsic}\openquestionindex{pr:Polish-intrinsic}{intrinsic circular orderability and tameness of Polish groups}
Kechris, Pestov and Todorcevic \cite[Theorem~4.7]{KPT}
characterize the extremely amenable closed subgroups of $S_\infty$
as the automorphism groups of Fra\"{\i}ss\'e limits of Fra\"{\i}ss\'e
order classes with the Ramsey property. Given a
Fra\"{\i}ss\'e order class $\mathcal K$ with limit $A$, the group
$\Aut(A)$ is extremely amenable iff $\mathcal K$ has the Ramsey
property \cite[Theorem~4.8]{KPT}.

Can one characterize the Polish groups $G$ satisfying each of the
following conditions, in particular among closed subgroups of $S_\infty$?
\ben
\item $G$ is int-c-ord.
\item $G$ is int-tame.
\item $G$ is conv-int-c-ord.
\item $G$ is conv-int-tame.
\een
What about the metric versions of these four conditions
(Definition~\ref{d:int-tame}(6))?
\end{problem}

The Polish group $\Aut(\Q_\circ)$ belongs to (1) and (3) by
Corollary~\ref{c:circular-minimal-factors}, although it is not extremely amenable.
For (3) one must consider all minimal strongly proximal systems,
whereas (4) is equivalent to tameness of $M_{sp}(G)$.

\smallskip
\noindent\emph{Some partial answers.}

\begin{prop}\label{p:intrinsic-metrizable}
Let $G$ be a Polish group.
\ben
\item If $G$ is int-c-ord, then $M(G)$ is metrizable.
\item If $G$ is conv-int-c-ord, then $M_{sp}(G)$ is metrizable.
\een
\end{prop}
\begin{proof}
In each case the indicated system is c-ordered by Definition~\ref{d:int-tame} and the discussion following it.
It has a dense separable orbit,
hence is hereditarily separable by Lemma~\ref{l:separable-COTS}.
By A.~Zucker \cite[\S3, Theorem~5.3 and Lemma~7.3, arXiv version]{Zuck}
both flows are maximally highly proximal, so a nonmetrizable one
would contain $\beta\N$, which has an uncountable discrete subspace
(see the proof of Proposition~\ref{r:incl}).
\end{proof}

For uniformly Lindel\"of groups (2) and (4) of
Problem~\ref{pr:Polish-intrinsic} are equivalent to their metric
versions. Indeed, if $X=M(G)$ or $M_{sp}(G)$ is non-tame, choose
$f\in C(X)$ with an independent sequence in $fG$
(Theorem~\ref{t:tame-f}). The cyclic factor $X_f$ is metrizable
by Remark~\ref{r:X_f}(5), minimal, and still non-tame since $f$
factors through it (Proposition~\ref{f:X_f}). This rules out
metr-int-tameness in the first case. In the second, $X_f$ is also
strongly proximal, so every subsystem of the compact metrizable
affine system $P(X_f)$ contains the non-tame Dirac copy of $X_f$.
The converse implications are immediate.

For countable discrete groups the four classes (1)--(4) of
Problem~\ref{pr:Polish-intrinsic} are,
respectively, the finite cyclic groups, the finite groups, the
amenable groups and the amenable groups. The same descriptions hold
for the four metric versions. Indeed, for (2) use
\cite[Theorem~8.4(4)]{GM-MoreTame18} and for (4) use
Theorem~\ref{t:discrete-conv-int-tame}. The corresponding circular
conditions imply the tame ones by Theorem~\ref{t:CoisWRN}.
For a finite group $G$ the regular action on $G$ is universal
minimal. An invariant circular order forces $G$ to be cyclic,
since the automorphisms of a finite circular order are rotations.
Conversely, every orbit of a finite cyclic group admits an invariant
circular order. Finally, amenability gives a fixed point in every
compact affine $G$-system.

\sk

\subsection{Other structures}

Pestov's theorem says equivalently that if $G$ acts
ultrahomogeneously on a linearly ordered set $X$, then
$M(G,\tau_p)$ is linearly ordered. Indeed, a minimal compact
linearly ordered $G$-system is a singleton. For circular orders
we have Theorem~\ref{main-ultra}.

\begin{question} \label{q:str}\openquestionindex{q:str}{invariant structures on universal minimal flows}
Let $G$ act effectively by automorphisms of a structure $(X,R)$.
Under what conditions does $M(G,\tau_p)$ admit a $G$-invariant
structure of the same type, compatible with its compact topology?
In particular, when does it suffice that every isomorphism between
finite substructures extend to an element of $G$?
\end{question}

For a relational structure one possible approach is suggested by
the proof of Theorem~\ref{main-ultra}. Suppose an extremely amenable
closed subgroup $H$ has precompact right coset space $G/H$ and its completion is an
inverse limit of finite structures. Suppose the bonding maps
preserve and reflect the relations on subsets on which they are
injective, and $G$ acts on the limit by compatible isomorphisms
between the stages. One can then read the relations on any finite
set of threads at a common coordinate separating them, as in
Lemma~\ref{invLimCirc}. Common refinement makes the result independent
of the coordinate. Axioms determined on finite subsets and inherited
by substructures pass to a minimal subsystem, which is a model of
$M(G,\tau_p)$. It remains in each case to check compatibility with
the topology of the limit and its closed substructures.

\section*{Notes to Chapter~\thechapter}

V.G.~Pestov's theorem on the extreme amenability of automorphism
groups of ultrahomogeneous linearly ordered sets and his description
of the universal minimal system of $H_+(\T)$
\cite[Theorems~5.4 and~6.6]{Pest-old} were important sources of
inspiration for this chapter. A.S.~Kechris, V.G.~Pestov and
S.~Todorcevic \cite{KPT} developed systematically the connection
between the Ramsey property and extreme amenability.

In our joint work with E.~Glasner \cite{GM-MoreTame18,GM-UltraHom19}
we studied intrinsic versions of tameness and their connections
with amenability. The circular analog of Pestov's theorem
(Theorem~\ref{main-ultra}) and its applications to automorphism
groups of c-ordered sets are from \cite{GM-UltraHom19}.

V.G.~Pestov \cite{Pest-pr18} and J.K.~Truss \cite{Truss}
independently proved that for every infinite cardinal $\tau$ there
exists an ultrahomogeneous circularly ordered set of cardinality $\tau$.
See also our joint paper with E.~Glasner
\cite[Proposition~8.1]{GM-UltraHom19}.

K.L.~Kozlov and B.V.~Sorin \cite{KozlovSorinEllis} studied Ellis
semigroup compactifications of transformation groups and their
relation to the Roelcke compactification, in particular for
automorphism groups of ultrahomogeneous chains. For circular orders
G.B.~Sorin \cite{SorinCirc25,SorinCirc26} described the maximal
equivariant compactification for ultrahomogeneous actions, studied its factors and constructed
the corresponding Ellis semigroup compactifications. His question
about stabilizers of gaps led to Remark~\ref{r:gap-full} and
Example~\ref{ex:gap-trivial}.

In \cite[\S3]{Me-KeyCirc} I used the six injective equivariant
compactifications of the rational circle to study coarser group
topologies on $G=\Aut(\Q_\circ)$. By \cite[Theorem~3.1]{Me-KeyCirc}
each stabilizer $G_q$, $q\in\Q_\circ$, is an extremely amenable
\emph{inj-key} subgroup\index[t]{inj-key subgroup} which is not
co-minimal. For the latter assertion see
Exercise~\ref{ex:circle-two-topologies}.
Here inj-key means that any two Hausdorff group topologies coarser
than $\tau_p$ which agree on $G_q$ agree on $G$. This example
answers a question from our joint work with M.~Shlossberg
\cite{MeShKey26}. The motivation came from a question of V.G.~Pestov
about Polish groups with metrizable universal minimal flows
\cite[Question~1.2]{Me-KeyCirc}.

The work of B.~Duchesne and M.~Tarocchi \cite{DuchesneTarocchi26}
on homeomorphism groups of Julia sets shows the distinction
between intrinsic circular orderability and its convex version
(Remark~\ref{r:diagrams}). Theorem~\ref{t:discrete-conv-int-tame}
answers our question with E.~Glasner
\cite[Question~7.1, arXiv v4]{GM-UltraHom19} on convex intrinsic
tameness of discrete groups. The proof uses the extremal
disconnectedness of the Furstenberg boundary established by
E.~Breuillard, M.~Kalantar, M.~Kennedy and N.~Ozawa
\cite[Proposition~2.4]{BKKO17}.

\chapter{Banach representations of topological groups}
\label{ch:TopGr}

This chapter draws in part on \cite{Me-nunit02,Me-opit07,GM-survey14}.
All topological groups in this chapter are Hausdorff.

Let $\K$ be a class of Banach spaces. We say that a topological group
$G$ is $\K$-\emph{representable}, and write $G\in\K_r$, if for some
$V\in\K$ there exists a topological group embedding
$h\colon G\hookrightarrow\Is(V)$ into the group of surjective linear
isometries of $V$ with the strong operator topology.%
\footnote{Inversion $g\mapsto g^{-1}$ is a topological isomorphism
of $G$ onto its opposite group $G^{op}$. Equivalently, one may
require a topological group embedding $G\hookrightarrow\Is(V)^{op}$.}
We say that $G$ is $\K$-\emph{trivial} if every strongly continuous
representation of $G$ on a member of $\K$ is trivial.

By Teleman's theorem \cite{Te} every topological group $G$ is
\emph{Banach representable}. Indeed, the representation on $\RUC(G)$
given by $h(g)f(x)=f(g^{-1}x)$ is strongly continuous, and evaluation
at $e$ recovers the topology since $\RUC(G)$ separates points and
closed sets. V.G.~Pestov~\cite{Pest-irr} showed, however, that some
abelian topological groups admit no nontrivial strongly continuous
irreducible representations on Banach spaces.

We will see that
$$
\mathit{TopGr}=\mathit{Ban}_r\supseteq\mathit{Ros}_r
\supsetneq\mathit{Asp}_r\supsetneq\mathit{Ref}_r
\supsetneq\mathit{Hilb}_r.
$$
The three strict inclusions are witnessed, in this order, by the
Polish groups $H_+[0,1]$, $c_0$ and $L_4[0,1]$.

The distinction between Asplund and reflexive representability
deserves special mention. In a recent preprint M. Lupini
\cite[Theorems~1.1 and~1.2]{Lupini-Tame} shows that the additive
group $c_0$ is Asplund representable, although $\Tame(c_0)$ does
not determine its norm topology. Together with the theorem of
Ferri and Galindo (Theorem~\ref{t:FG}), this answers a question
of Glasner and Megrelishvili (Theorem~\ref{q:asp}).

A group is Euclidean-approximable if its finite-dimensional
orthogonal representations jointly induce its topology. These are
exactly the precompact groups. Indeed, the product of the orthogonal
groups is compact, and conversely one applies the Peter--Weyl theorem
to the compact completion.

Every locally precompact group is Hilbert representable.
It suffices to restrict the left regular representation of its locally
compact completion $L$ on $L_2(L,\sigma)$, where $\sigma$ is a left
Haar measure. For each identity neighborhood $U$ in $L$ choose a
relatively compact open identity neighborhood $W$ with
$WW^{-1}\subset U$. The diagonal coefficient of the normalized
characteristic function of $W$ is $1$ at $e$ and vanishes off $U$.
Thus the representation is a topological embedding
(see Gelfand--Raikov \cite[p.~314]{Gelf-Raikov}).

Hilbert trivial groups are also called \emph{exotic}
(Herer--Christensen \cite{HC}, Banaszczyk \cite{Ba}).
There are Polish groups with this property.

For example, $\ell_2/D$ is exotic for a suitable discrete subgroup
$D$ of $\ell_2$ \cite{Ba}. On the other hand, the additive group of
a nonzero real Banach space $V$ cannot be exotic. The rotations
through the angles $f(v)$, $f\in V^*$, separate points, and their
Hilbert direct sum gives a continuous injective representation.
In the weak topology $V$ is even Hilbert representable, since it
embeds into $\R^{V^*}$.

In the norm topology neither $c_0$ nor $C[0,1]$ is Hilbert
representable. Indeed, $c_0$ is uniformly universal for separable
metrizable uniform spaces \cite{Ahar}, whereas Hilbert space is
not \cite{Enflo}. Apply Theorem~\ref{uniform} below and observe that
$C[0,1]$ contains an isometric copy of $c_0$ given by disjointly
supported continuous functions of norm one.

By the Gelfand--Naimark--Segal construction a group is Hilbert
representable if and only if its continuous positive definite
functions separate the identity from closed sets missing it.
For $1\le p\le 2$, Schoenberg's theorem gives the continuous
positive definite function $f(v)=\exp(-\|v\|_p^p)$ on $L_p(\mu)$.
Indeed, for $0<p<2$ the formula
$$
 |t|^p=c_p\int_0^\infty(1-\cos st)s^{-1-p}\,ds\qquad(c_p>0)
$$
gives negative type on $\R$ and integration gives negative type
of $\|u-v\|_p^p$. For $p=2$ use the Hilbert space identity.
Thus $L_p(\mu)$ is Hilbert representable for $1\le p\le 2$.

Every non-Archimedean group $G$ is Hilbert representable. For each
open subgroup $U$ the permutation representation on $\ell_2(G/U)$
is strongly continuous, as one sees first on finitely supported
vectors. The diagonal coefficient of $\delta_U$ is the characteristic
function of $U$, and these subgroups form a base at $e$.

Recall that a continuous bounded function
$f\in C^b(G)$ on a topological group
$G$ is called {\it weakly almost periodic}
(in short: {\it wap}) in the
sense of Eberlein \cite{Eb} if the orbit $fG$ of $f$ in
$C^b(G)$ is relatively weakly compact.
The subset $\WAP (G)$ of all wap functions in $C^b(G)$
forms a closed (left and right)
translation-invariant subalgebra.
Every continuous positive definite function is wap
\cite{BJM}.

The compactification
$j\colon G \to G^w$ induced by the algebra $\WAP(G)$ is the
{\it universal semitopological compactification} of $G$.

For every reflexive Banach space $E$, the semigroup
$$\Theta(E)_w:=\{s\in L(E,E):\|s\|\leq 1\}$$
of all contractive linear operators
forms a compact semitopological semigroup in
the weak operator topology. %
Indeed, the contraction ball is closed in the compact product
of the weak balls $\|x\|B_E$, $x\in E$, and multiplication is
separately continuous. Conversely, every compact Hausdorff
semitopological semigroup is isomorphic to a closed subsemigroup
of such a $\Theta(E)_w$ (Theorem~\ref{f:sem-in-ref}).
By Lawson \cite[Corollary~6.3]{La74} every subgroup of a compact
Hausdorff semitopological semigroup is a topological group in the
subspace topology.

\begin{fact} \label{fact2.2} \cite[Theorem~4.1]{Me-OperTop01}
	A topological group $G$ is (strongly) reflexively representable if and only if the algebra $\WAP(G)$ determines the topology of $G$.
\end{fact}

The weak operator version appears earlier in \cite{Sht}.

By \cite[Theorem~2.8]{Me-OperTop01} the strong and weak operator
topologies coincide on $\Is(V)$ when $V$ has the point of continuity
property (PCP), in particular when $V$ is reflexive.

\section{Groups which are not reflexively representable}\label{s:gr-repr}

Let $H_+[0,1]$ denote the Polish group of orientation preserving
homeomorphisms of the closed interval with the compact-open topology.
Every wap function on $H_+[0,1]$ is constant
\cite[Main Theorem~3.1]{Me-Rup01}. Hence every weakly continuous
representation of this group by linear isometries of a reflexive
space is trivial, since all its matrix coefficients are wap.

In fact, $H_+[0,1]$ is even Asplund trivial
(Theorem~\ref{t:Asp-triv}, Glasner and Megrelishvili~\cite{GM-NewAlg08}).

\begin{remark}\label{r:Lelek-WAP}
The homeomorphism group of the \emph{Lelek fan} is also WAP-trivial
\cite[\S4]{BenTs}. The group $H_+(\T)$ of orientation preserving
homeomorphisms of the circle is even Asplund trivial
\cite[Remarks~7.5(2), arXiv version]{GM-MoreTame18}.
\end{remark}

\sk
Glasner and Megrelishvili asked whether there exists an \emph{abelian}
group which is not reflexively representable
\cite[Question~6.3]{Me-opit07}, \cite[Problem~6.11(2)]{GM-NewAlg08}.
Ferri and Galindo answered this question and several related questions
from \cite{Me-opit07}.

\begin{thm} \label{t:FG}
	\emph{(Ferri and Galindo \cite[Theorem~2.4]{FGwap})}
	The additive group $c_0$ with its norm topology is not reflexively representable.
\end{thm}

Nevertheless, $c_0$ admits a continuous injective representation
even on a Hilbert space, as observed in the introduction.

\begin{question} {\rm (Ferri and Galindo, see \cite[Question~6.10]{DM-survey13})}
	\label{q:FerriGalindo}\openquestionindex{q:FerriGalindo}{injective reflexive representations of abelian groups}

	Does every \emph{abelian} topological group $G$ admit a continuous
	injective representation on a reflexive Banach space?
	Equivalently, does $\WAP(G)$ separate the points of $G$?
\end{question}

For the equivalence, take matrix coefficients in one direction and
the $\ell_2$-sum of the reflexive representations associated to a
point-separating family of wap functions in the other
(Theorem~\ref{t:matTame} and Lemma~\ref{l:sum}).

For the wider class of two-step nilpotent groups the answer is negative.
By \cite[Theorem~6.11]{DM-survey13} the Polish Heisenberg group
$H(c_0)$ admits no continuous injective representation on a reflexive
Banach space.

\sk

\begin{thm}\label{uniform} \textup{(cf.~\cite[Fact~6.6]{Me-opit07})}
Let $G$ be a metrizable topological group and let $\K$ be one of the
classes of Hilbert, reflexive, Asplund and Rosenthal spaces. Then $G$ is
$\K$-representable iff for some strongly continuous representation
$h\colon G\to\Is(V)$, $V\in\K$, and some $v\in V$, the orbit map
$g\mapsto h(g)v$ is a uniform embedding of $(G,\U_L)$ into $V$.
If $G$ is separable, $V$ can be chosen separable.
\end{thm}
\begin{proof}
Suppose that $\pi\colon G\hookrightarrow\Is(E)$ is a topological
group embedding for the strong operator topology, $E\in\K$. We may
assume that $G$ is nontrivial. For each member of a countable local
base at $e$ choose a basic strong operator neighborhood of the identity
whose inverse image is contained in that member. List the nonzero test
vectors, normalized, as $u_j$, repeating them if necessary. Since
$$
 \|\pi(g)u_j-\pi(h)u_j\|=\|u_j-\pi(g^{-1}h)u_j\|,
$$
these pseudometrics generate $\U_L$. Take the diagonal representation
$h$ on $V=(\bigoplus_{j\ge1}E)_{\ell_2}$ and put $v=(2^{-j}u_j)_{j\ge1}$.
By Lemma~\ref{l:sum}, $h$ is strongly continuous and $V\in\K$.
The orbit map $g\mapsto (2^{-j}\pi(g)u_j)_{j\ge1}$ is a uniform
embedding. Indeed, the squared distance in the tail is at most
$4\sum_{j>N}4^{-j}$, and each coordinate orbit map is recovered
by a scaled projection. For separable $G$ take the closed linear
span of the orbit.

Conversely, if a single orbit map is a uniform embedding, then
$h$ is a topological embedding, since evaluation at $v$ is continuous
in the strong operator topology.
\end{proof}

In particular, $\Is(\ell_2)$ with its left uniformity embeds uniformly
into $\ell_2$ \cite[Lemma~3.6]{Me-nunit02}. For a metrizable group $G$,
Hilbert representability is equivalent to the existence of a \emph{single}
continuous real positive definite function $\varphi$ with $\varphi(e)=1$
and $\sup_{g\notin U}\varphi(g)<1$ for every proper identity
neighborhood $U$. Indeed, use a unit vector $v$ in the orbit construction and put
$\varphi(g)=\langle h(g)v,v\rangle$. Then
$\|h(g)v-v\|^2=2-2\varphi(g)$. Conversely, use the
Gelfand--Naimark--Segal construction.

Kalton
\cite[Corollary~4.3 and Proposition~4.7]{Kalt} showed that neither
$c_0$ nor the classical quasi-reflexive James space $J$ embeds
uniformly into a reflexive Banach space. This gives another proof
of Theorem~\ref{t:FG} and shows that $J$ is not reflexively
representable either (see also \cite{BBFstable}).

\sk

\section{Reflexive and Hilbert representations}\label{s:ref-hilb}

Do the classes $\mathit{Ref}_r$ and $\mathit{Hilb}_r$ coincide?
The example of the additive group $L_4[0,1]$ in
\cite[Theorem~3.1]{Me-nunit02} distinguishes them
(see Theorem~\ref{main} below).
For the related question of Shtern concerning point-separating
families of representations see Pestov \cite[Question~2.5.15]{Pe-where99}.
The continuous characters of $L_4[0,1]$ separate points.
The generalized Heisenberg group $H(L_4[0,1])$ is reflexively
representable, although its continuous unitary representations
do not separate points \cite[Theorem~6.8]{DM-survey13}.

\sk

Let $(\Omega,B,\mu)$ be a measure space.
The corresponding standard space $L_p(\Omega,B,\mu)$
($1 \leq p < \infty$) will be denoted
simply by $L_p(\mu)$.

\begin{thm}\label{main}
Let $1\leq p<\infty$.
\ben
\item The additive group $L_p(\mu)$ is reflexively representable.
\item If $L_p(\mu)$ is infinite-dimensional, it is Hilbert representable
iff $1\leq p\leq2$.
\een
\end{thm}

For the proof recall Grothendieck's criterion
(Section~\ref{s:Groth-DLP}, Fact~\ref{f:GrothDLP}(1) and
Definition~\ref{d:WAP}(1)).

\begin{fact}\label{factgroth} \textup{(\cite{BJM,Ru})}
A function $f\in C^b(G)$ is wap iff $(g,h)\mapsto f(gh)$ has the
double limit property \textup{(DLP)} on $G\times G$.
\end{fact}

\vskip 0.3cm
\begin{lem} \label{lemmagr}
	Let $G$ be a topological group admitting a compatible left-invariant
	metric $d$ with DLP. Then $G$ is reflexively representable.
\end{lem}
\begin{proof}
Put $\phi(g)=(1+d(e,g))^{-1}$. We have
$\phi(g_nh_m)=(1+d(g_n^{-1},h_m))^{-1}$.
Suppose both iterated limits exist. If both are zero there is
nothing to prove. Otherwise some row or column has a positive
limit, so one of the two sequences of points is bounded.
If the other is unbounded, pass to a subsequence escaping every
bounded ball. The triangle inequality gives convergence to zero
uniformly against the bounded sequence, contradicting the positive
iterated limit. Thus both sequences are bounded. We may now invert
the scalar transform on a compact interval bounded away from zero
and apply DLP for $d$. By Fact~\ref{factgroth}, $\phi\in\WAP(G)$.
For each $a\in G$ the wap function
$g\mapsto\phi(a^{-1}g)=(1+d(a,g))^{-1}$ separates $a$ from every
closed set missing it. Apply Fact~\ref{fact2.2}.
\end{proof}

\begin{exer}\label{mainlemma}
Give an elementary proof of Theorem~\ref{main}(1) for $p=2k$,
where $k$ is a positive integer. Use the binomial formula to show directly
that $(u,v)\mapsto\|u+v\|_{2k}$ has DLP on the real space $L_{2k}(\mu)$.
\end{exer}

For the Hilbert case we need the following fact.

\begin{fact} \label{AMM}
	(Aharoni--Maurey--Mityagin \cite{AMM})
	For $2<p < \infty$, an infinite-dimensional
	$L_p(\mu)$ space is not uniformly
	embeddable into a Hilbert space.
\end{fact}

\begin{proof}[Proof of Theorem~\ref{main}]
(1) By Krivine and Maurey~\cite{KMa}, $L_p(\mu)$ is stable, i.e.,
the norm metric has DLP. No separability assumption is needed here.
Two sequences with finite iterated limits of the distances
are bounded, by fixing one row and one column. They lie in a
separable $L_p$-subspace. Indeed, the union of the nonzero sets of
their representatives is $\sigma$-finite. On this union take the
$\sigma$-algebra generated by these functions and a countable
cover by sets of finite measure.
Now apply Lemma~\ref{lemmagr}.

(2) For $1\leq p\leq2$ use Schoenberg's positive definite function
$v\mapsto\exp(-\|v\|_p^p)$ from the introduction. For $p>2$ a
Hilbert representation inducing the topology would give a uniform
embedding into a Hilbert space by Theorem~\ref{uniform}, contrary
to Fact~\ref{AMM}.
\end{proof}
For more on uniform embeddings into Hilbert spaces see~\cite{BL}.
\sk

Glasner and Weiss \cite[Theorems~4.1 and~4.2, Proposition~4.3]{GW-hilb}
exhibited a Polish \emph{monothetic} group $P$ which is reflexively
but not Hilbert representable. More precisely, $P$ is a Banaszczyk
group of the form $\ell_4(\N)/\Gamma$, where $\Gamma$ is a suitable
discrete subgroup of $\ell_4(\N)$ (see \cite{Ba}). They also proved
that if a Polish monothetic group $P$ is Hilbert representable and
$K\le P$ is compact, then $P/K$ is Hilbert representable
\cite[Corollary~5.3]{GW-hilb}.

Every Schwartz locally convex space is reflexively representable
\cite[Corollary~3.3]{FGwap}, but may fail to be Hilbert representable,
as does $S(c_0)$, the space $c_0$ with its Schwartz topology
\cite[Theorem~4.3, arXiv version]{Galindo06}.

\sk

For a metrizable amenable group $G$, Hilbert representability is
equivalent to uniform embeddability of $(G,\U_L)$ into a Hilbert
space. See \cite{AMM} and Galindo \cite[Corollary~2.4 and
Remark~2.5, arXiv version]{Galindo06} for the abelian case and
the observation on amenability.
One implication follows from Theorem~\ref{uniform}. For the converse,
let $F\colon (G,\U_L)\to H$ be a uniform embedding into a Hilbert
space. Take a right-invariant mean $M$ on the bounded functions
uniformly continuous for $\U_L$ and put
$$
 K(g,h)=M_x\big(\exp(-\|F(xg)-F(xh)\|^2)\big).
$$
Fixed right translations are uniformly continuous for $\U_L$, so
$M$ applies. The Gaussian kernels are positive definite by
Schoenberg's theorem and continuous in $(g,h)$ uniformly in $x$.
Thus $K$ is continuous and positive definite, and right invariance
of $M$ gives left invariance of $K$. Given an identity neighborhood
$U$, uniform continuity of $F^{-1}$ on $F(G)$ gives $\delta>0$
with $\|F(x)-F(xu)\|\ge\delta$ whenever $u\notin U$. Hence
$K(e,u)\le e^{-\delta^2}<1=K(e,e)$ off $U$, as required.

The following example settles the reflexive case of
\cite[Question~6.9]{Me-opit07}. Tsirelson's reflexive space embeds
isometrically into itself, but its additive group is not reflexively
representable \cite[Theorem~4.2]{BBFstable}. Thus a uniform embedding
of $(G,\U_L)$ into a reflexive Banach space need not imply reflexive
representability of $G$, even for metrizable $G$. Here is the
corresponding question for Hilbert spaces \cite[Question~4.4]{Me-nunit02}.

\begin{question} \label{q:unif-repr}\openquestionindex{q:unif-repr}{uniform embeddings and Hilbert representability}
Let $G$ be a metrizable group. If $(G,\U_L)$ embeds uniformly into
a Hilbert space, is $G$ Hilbert representable?
\end{question}

\begin{exer}\label{ex:Hilb-open}
Let $H$ be an open subgroup of a topological group $G$. Prove that
$G$ is Hilbert representable iff $H$ is Hilbert representable.
Deduce that Question~\ref{q:unif-repr} has an affirmative answer
whenever $G$ has an open amenable subgroup.
\end{exer}

\sk
The free abelian topological group $A(X)$ is Hilbert representable
for every Tychonoff space $X$ \cite{Galindo06,Usp-new}.
For the free topological group $F(X)$ we asked the following questions
\cite[Question~6.10]{Me-opit07}, \cite[Question~10.9]{GM-survey14}.

\begin{question} \label{q:F(X)}\openquestionindex{q:F(X)}{reflexive and Hilbert representability of $F(X)$}
	Let $X$ be a Tychonoff space (even a compact space).
	\begin{enumerate}
		\item
		Is the free topological group $F(X)$
		reflexively representable?
		\item
		\emph{(See also Pestov~\cite[Questions~35 and~36]{Pest-opit})}
		Is $F(X)$
		Hilbert representable?
	\end{enumerate}
\end{question}

Every abelian Polish group is a topological factor-group of a closed
abelian subgroup of $U(\ell_2)$ with the strong operator topology
(Gao and Pestov \cite[Corollary~3.3]{Ga-P}).

\begin{question}[Kechris]
	\label{q:Kechris}\openquestionindex{q:Kechris}{Polish quotients of subgroups of $U(\ell_2)$ (Kechris)}
\cite[Question~34]{Pest-opit}, \cite[Question~6.13]{Me-opit07},
\cite[Question~10.10]{GM-survey14}
	Is every Polish group a topological factor-group of a subgroup
	of $U(\ell_2)$ with the strong operator topology?
\end{question}

If a topologically simple Polish group $G$ contains a copy of
$H_+[0,1]$, then $G$ is reflexively trivial (Lemma~\ref{l:observation},
cf.~\cite[Corollary~1.4]{Pe-new}). For instance, the isometry group
$\Is(\U_1)$ of the Urysohn sphere
contains every Polish group
and is even Asplund trivial (Theorems~\ref{f:usp} and~\ref{t:conclusions}(3)).

Glasner and Megrelishvili asked whether
$\mathit{Asp}_r\setminus\mathit{Ref}_r$ is nonempty
\cite[Question~6.17]{Me-opit07}, \cite[Problem~6.11(1)]{GM-NewAlg08}.
In \cite[Question~10.12]{GM-survey14} we asked for a Polish example.

\begin{thm} \label{q:asp}
The additive Polish group $c_0$ is Asplund representable but is
not reflexively representable.
\end{thm}
\begin{proof}
Lupini \cite[Theorem~1.2]{Lupini-Tame} gives a strong operator
embedding $c_0\hookrightarrow\Is(V)$ with $V$ a real Asplund space
isomorphic to $c_0$. All its matrix coefficients are almost periodic.
The second assertion is due to Ferri and Galindo (Theorem~\ref{t:FG}).
\end{proof}

\begin{question} \label{q:BanSpWAP}\openquestionindex{q:BanSpWAP}{reflexive representability of additive Banach groups}
	For which Banach spaces $X$ is the additive group of $X$
	reflexively representable? Equivalently, when does $\WAP(X)$
	separate points and closed subsets?
\end{question}

Theorem~\ref{t:FG} answers the original question about all Banach
spaces \cite[Question~4.1]{Me-nunit02} negatively. For the spaces
$L_p(\mu)$, $1\leq p<\infty$, see Theorem~\ref{main}.

In view of Lemma~\ref{lemmagr} one may also ask for which Banach
spaces the original norm or an equivalent norm has DLP%
\openquestionintext{q:norm-DLP}{\S\ref*{s:ref-hilb}}{DLP for the original norm or an equivalent norm}
(see~\cite[p.~622]{Me-nunit02}).
For $c_0$ put $u_n=e_n$ and $v_m=\sum_{i=1}^m e_i$. Then
$\|u_n+v_m\|_\infty$ is $2$ for $n\le m$ and $1$ for $n>m$. Thus
$$
 \lim_n\lim_m\|u_n+v_m\|_\infty=2,\qquad
 \lim_m\lim_n\|u_n+v_m\|_\infty=1.
$$
By Lemma~\ref{lemmagr} and Theorem~\ref{t:FG} no equivalent norm
on $c_0$ has DLP.

\begin{exer}\label{ex:DLP-renorm}
Prove that a Banach space $V$ is finite-dimensional iff every
equivalent norm on $V$ has DLP. More precisely, if $V$ is
infinite-dimensional, find a continuous seminorm $p$ on $V$ such
that $\|\cdot\|+tp$ fails DLP for every $t>0$.
\end{exer}

Lemma~\ref{lemmagr} led to two questions about left-invariant metrics
and pseudometrics with DLP \cite[Questions~4.2 and~4.3]{Me-nunit02}.
The following theorem answers both.

\begin{thm} \label{q:ref1}
\ben
\item A topological group $G$ is reflexively representable iff its
left uniformity is generated by a family of continuous left-invariant
pseudometrics with DLP, bounded by $1$.
\item A metrizable group is reflexively representable iff it admits
a compatible left-invariant metric with DLP. The metric can be chosen
bounded.
\een
\end{thm}
\begin{proof}
(1) For necessity we modify the construction of I.~Ben Yaacov,
A.~Berenstein and S.~Ferri \cite[Theorem~3.3]{BBFstable}.
Let $G$ be reflexively representable and $U_0$ a symmetric
identity neighborhood. Starting with $n=0$, choose
$h_n\in\WAP(G)$ with values in $[0,1]$, vanishing at $e$ and equal
to $1$ off $U_n$. By Fact~\ref{fact2.2}, a basic neighborhood given by
finitely many wap functions lies in $U_n$. Take the maximum of the
corresponding $|f(g)-f(e)|$ divided by their tolerances and truncate at $1$. Put $f_n(g)=\max\{h_n(g),h_n(g^{-1})\}$. Inversion preserves
$\WAP(G)$ by Fact~\ref{factgroth}.
By Theorem~\ref{c-waplight} choose a symmetric identity neighborhood
$U_{n+1}\subseteq U_n$ such that
\[
 |f_i(xu)-f_i(x)|\le 2^{-n-2}\qquad
 (i\le n,\ x\in G,\ u\in U_{n+1}).
\]
Put $p(x)=\sup_{i\ge0}2^{-i}f_i(x)$. Then $p\in\WAP(G)$ by uniform
convergence of the finite maxima, and $p(y)<2^{-k}$ implies $y\in U_k$.

Since $p(g^{-1})=p(g)$, we may assume $p(y)\le p(x)$, replacing
$(x,y)$ by $(y^{-1},x^{-1})$ if necessary. If $2^{-k-1}\le p(y)<2^{-k}$ for some $k\ge0$,
then for $i<k$ we have $2^{-i}f_i(xy)\le p(x)+2^{-k-1}$, and for
$i\ge k$ we have $2^{-i}f_i(xy)\le 2p(y)$. Thus
$p(xy)\le p(x)+p(y)$. This is clear for $p(y)=1$, and if $p(y)=0$
the displayed estimate gives $f_i(xy)=f_i(x)$ for all $i$.
Hence $d(x,y)=p(x^{-1}y)$ is a continuous left-invariant pseudometric
with DLP by Fact~\ref{factgroth}. Since $d(e,g)=1$ off $U_0$,
these pseudometrics generate $\U_L$.

Conversely, for each such $d$ the function $g\mapsto d(e,g)$ is
wap by Fact~\ref{factgroth}, since $d(e,gh)=d(g^{-1},h)$.
These functions and their left translates determine the topology.
Apply Fact~\ref{fact2.2}.

(2) In the metrizable case choose a countable family $(d_n)_{n\geq1}$
as in (1), using a countable base at $e$. Then
$d=\sum_{n\geq1}2^{-n}d_n$ is a bounded compatible left-invariant
metric. The function $d(e,\cdot)$ is wap by uniform convergence,
so $d$ has DLP by Fact~\ref{factgroth}. The converse is
Lemma~\ref{lemmagr}.
\end{proof}

For the stable metric characterization in (2) see
Ben Yaacov, Berenstein and Ferri \cite[Proposition~3.2 and
Theorem~3.3]{BBFstable} and Ferri, G\'omez and Neufang
\cite[Corollary~3.5(ii)]{FGN24}. The former authors use it to
give another proof of Theorem~\ref{t:FG} and to obtain the result
on Tsirelson's space used before Question~\ref{q:unif-repr}
\cite[Theorems~4.1 and~4.2]{BBFstable}.

A separate question concerns a particular metric on the free group
\cite[p.~623, following Question~4.3]{Me-nunit02}.

\begin{question} \label{q:ref2}\openquestionindex{q:ref2}{the double limit property for Graev metrics}
For which pointed metric spaces $(X,d,e)$ with DLP does the
two-sided invariant \emph{Graev metric}\index[t]{Graev metric}
on the free group $F(X\setminus\{e\})$, with $e$ as the identity,
have DLP?
\end{question}

\begin{prop}\label{p:Graev-DLP} \AIproofmark[OpenAI Codex]
Let $(X,d,e)$ be a pointed metric space with DLP. Then the Graev
metric $\delta$ on $F(X\setminus\{e\})$ has DLP on every set of
words of bounded reduced length.
\end{prop}
\begin{proof}
For a metric with DLP the iterated limits commute also in
$[0,\infty]$ whenever both exist. Indeed, if one is finite, a row
or column with finite limit shows that one sequence is bounded.
The triangle inequality and finiteness of the outer limit then
give boundedness of the other sequence.

Let $(u_n)$ and $(v_m)$ be sequences of words of bounded length for
which both iterated limits of $\delta(u_n,v_m)$ exist. Passing to
subsequences, fix the lengths and the signs of the letters in each
sequence. Apply Uspenskij's formula \cite[\S2]{Usp-sub} to the
\emph{unreduced} concatenation $u_n^{-1}v_m$, taking $k(x)=d(x,e)$.
For each noncrossing partial pairing of positions with opposite
signs we sum $d(x,y)$ over paired letters and $d(x,e)$ over
unpaired letters, where $x,y$ denote the underlying generators.
The minimum of these sums is $\delta(u_n,v_m)$.

The family of pairings is finite and independent of $n,m$.
Each summand depends on one index only or has the form $d(x_n,y_m)$.
By successive diagonal extractions in $[0,\infty]$ we may suppose
that all row and column limits and both iterated limits of every
summand exist. The two orders give the same limits by the preceding observation.
This remains true for the minimum of the sums, since addition and finite
minima are continuous on $[0,\infty]$.
\end{proof}

Thus in any counterexample to Question~\ref{q:ref2} the lengths
in at least one of the two sequences must tend to infinity.
Bounded distance from the identity does not suffice to bound the
lengths. For distinct generators $a,b$ we have
$\delta(a^nba^{-n},e)=d(b,e)$ for every $n$.

For further results on Banach spaces and representability see
the survey of M.~A. Sofi \cite{Sofi19}.

\section{Representations on Rosenthal Banach spaces}\label{s:Ros-groups}

\begin{thm} \label{H_+} \cite[Theorem~7.8, arXiv version]{GM-AffComp13}
	The group $G=H_+[0,1]$ is representable on a separable Rosenthal space.
\end{thm}
\begin{proof}
Every element of $E(G,[0,1])$ is nondecreasing. Hence this
enveloping semigroup is a closed subspace of the Helly compactum
and the system is tame by Theorem~\ref{D-BFT}. Alternatively,
apply Theorem~\ref{t:CoisWRN} to the natural ordered action.
Since $[0,1]$ is metrizable, the action admits a proper representation
on a separable Rosenthal space (Theorem~\ref{t:Bomba}(2),
\cite[Theorem~6.9]{GM-rose12}). As in the proof of
Theorem~\ref{t:GrRepr}, strong convergence implies uniform
convergence of the induced homeomorphisms of $[0,1]$.
Thus we obtain a topological group embedding.
\end{proof}

\begin{remark} \label{r:moreH_+} \
	\ben
	\item
	Every strongly continuous representation on an Asplund space
	has the \emph{adjoint continuity property} (Theorem~\ref{t:dual}).
	The representation in Theorem~\ref{H_+} shows that this can
	fail for Rosenthal spaces. Its dual action on $V^*$ cannot be
	norm continuous, since every adjoint continuous (co)representation
	of $H_+[0,1]$ is trivial (Theorem~\ref{t:conclusions}(2),
	\cite[Theorem~10.3(2)]{GM-NewAlg08}). See also
	\cite[Remark~7.9(1), arXiv version]{GM-AffComp13} for the
	independent observation of Uspenskij.
	\item
	The enveloping semigroup compactification $j\colon G\to E$
	of $(G,[0,1])$ is a topological embedding into a tame semigroup
	(Lemma~\ref{l:both}(2) and Theorem~\ref{t:EnvTame}).
	The Rosenthal compactum $E$ is separable since $j(G)$ is dense
	and $G$ is separable. To see that $j$ is an embedding, fix $g\in G$
	and choose a finite partition of $[0,1]$ on each of whose intervals
	the oscillation of $g$ is less than $\varepsilon$. If $h\in G$
	differs from $g$ by less than $\varepsilon$ at the partition
	points, monotonicity gives $\|h-g\|_\infty\le 2\varepsilon$.
	Thus the pointwise and compact-open topologies agree on $j(G)$.
	\een
\end{remark}

\begin{thm} \label{t:GrRep} (cf.~\cite[Theorem~7.7, arXiv version]{GM-AffComp13})
Let $G$ be a topological group such that $\Tame(G)$
(respectively, $\Asp(G)$, $\WAP(G)$) separates points and closed subsets.
Then there exists a Rosenthal (respectively, Asplund, reflexive) Banach space
	$V$ and a topological group embedding $h\colon  G \hookrightarrow \Is(V)$ with respect to the strong topology.
	Furthermore, if $G$ is second countable then we can suppose in addition that $V$ is separable.
\end{thm}
\begin{proof}
Choose a family $(f_i)_{i\in I}$
in the indicated algebra generating the topology of $G$. By
Theorem~\ref{t:matTame} each $f_i$ has the form
$f_i(g)=\langle v_i g,\psi_i\rangle$ for a strongly continuous
co-representation $h_i$ on a space $V_i$ of the corresponding class.
For the WAP case use also Theorem~\ref{c-waplight}.
The $\ell_2$-sum of the $h_i$ is a strongly continuous co-representation
on a space of the same class by Lemma~\ref{l:sum}. Placing $v_i$ and
$\psi_i$ in the $i$-th coordinates realizes $f_i$ as a coefficient
of this sum. Since the coefficients are continuous for the strong
operator topology and the $f_i$ generate the Hausdorff topology of
$G$, the co-representation is a topological embedding. Composing
with inversion gives the required homomorphism.

If $G$ is second countable, a countable subfamily already generates
its topology. Indeed, cover each member of a countable base by
basic open sets determined by finitely many $f_i$ and take a
countable subcover. Replace each remaining $V_i$ by
$\overline{\operatorname{span}}(v_iG)$ and restrict $\psi_i$ to this
subspace. The orbit $v_iG$ is norm separable by strong continuity,
so the resulting $\ell_2$-sum is separable.
\end{proof}

\begin{question} \label{q:TGr-RosRepr}\openquestionindex{q:TGr-RosRepr}{Rosenthal representability of Polish groups}
	Is every Polish topological group Rosenthal representable?
	Equivalently, is the group $\Homeo([0,1]^{\N})$ with the
	compact-open topology Rosenthal representable? Equivalently, is the isometry
	group $\Is(\mathbb U)$ of the Urysohn space $\mathbb U$ with
	the pointwise topology Rosenthal representable?
\end{question}

Indeed, both groups are universal \cite{Usp-86,Usp-Ury90} and
representability passes to topological subgroups. Glasner and
Megrelishvili posed Question~\ref{q:TGr-RosRepr} in
\cite[Question~7.10, arXiv version]{GM-AffComp13},
\cite[Question~10.5]{GM-survey14}. They also asked whether the
universal tame compactification is an embedding for every Polish
group \cite[Question~7.6, arXiv version]{GM-MoreTame18}.

Lupini's preprint \cite[Theorem~1.1 and Corollary~6.4]{Lupini-Tame}
gives a negative answer to the latter question. Every neighborhood
of zero for the topology induced by $\Tame(c_0)$ meets the unit
sphere of $c_0$ (see Theorem~\ref{q:c0}). Since tame
functions restrict to tame functions on subgroups, the failure of
topology determination passes to every group containing a topological
copy of $c_0$, in particular to both universal Polish groups above.
Yet $c_0$ itself is even Asplund representable (Theorem~\ref{q:asp}).
Since $\Asp(c_0)\subseteq\Tame(c_0)$, the sufficient condition in
Theorem~\ref{t:GrRep} is not necessary in the Rosenthal and Asplund
cases. For Question~\ref{q:TGr-RosRepr} itself see the Notes below.

\filbreak
\section*{Notes to Chapter~\thechapter}

W.~Ruppert~\cite{Ru} discussed the question whether $\WAP(G)$
determines the topology of every topological group. V.G.~Pestov
conjectured that every wap function on $H_+[0,1]$ is constant.
My proof of this conjecture~\cite{Me-Rup01} gave a negative answer
to this question. In our joint work with E.~Glasner we proved
that this group is Asplund trivial~\cite{GM-NewAlg08} and later that
it is Rosenthal representable~\cite{GM-AffComp13}.

In~\cite{Me-nunit02} I used the additive group $L_4[0,1]$ to
distinguish reflexive and Hilbert representability.
Exercise~\ref{mainlemma} gives the elementary argument for even
exponents. The general result in Theorem~\ref{main}(1) comes from
the theory of stable Banach spaces initiated by J.-L.~Krivine and
B.~Maurey~\cite{KMa}. F.~Chaatit~\cite{Ch} proved that every
separable stable Banach space is reflexively representable as a
group. For the role of stable metrics on groups see
I.~Ben Yaacov, A.~Berenstein and S.~Ferri~\cite{BBFstable}.

The construction in Exercise~\ref{ex:DLP-renorm} goes back to an
example of B.~Bollob\'as for $\ell_2$. See D.J.H.~Garling~\cite{Garling}
and J.~Iovino~\cite[p.~13, author version]{Iovino-stable}.
M.~Lupini~\cite[Theorem~4.1 and Corollary~4.8]{Lupini-norms}
proved that on every infinite-dimensional Banach space an arbitrarily
small equivalent renorming can give the function
$(x,y)\mapsto\|x+y\|$ the independence property on the unit ball.
This implies failure of DLP.

V.G.~Pestov~\cite[Questions~34--36]{Pest-opit} drew attention to
Kechris's question and to unitary representations of free topological
groups. Following J.~Galindo's result for compact spaces~\cite{Galindo06},
V.V.~Uspenskij~\cite[Theorem~1.1 and \S4]{Usp-new} proved Hilbert
representability of both $A(X)$ and the free locally convex space
$L(X)$ for every Tychonoff space $X$.

The partial answer to Question~\ref{q:ref2} in
Proposition~\ref{p:Graev-DLP} uses Uspenskij's formula for the
Graev seminorm on arbitrary words~\cite[\S2]{Usp-sub}. The method of
noncrossing pairings goes back to O.V.~Sipacheva and
V.V.~Uspenskij~\cite[p.~22]{SU-Graev87}. See also L.~Ding and
S.~Gao~\cite[Theorem~3.6]{DG-Graev07}, K.~Slutsky~\cite[Theorem~1.3]{SlutskyGraev}
and the Notes to Chapter~\ref{ch: FreeTopG-sp}.

In the project \emph{Topology by Example}, D.R.~MacIver with
OpenAI Codex~\cite{MacIverGroups26} reports negative answers to
Questions~\ref{q:FerriGalindo}, \ref{q:unif-repr} and~\ref{q:TGr-RosRepr}
and a positive answer to Question~\ref{q:Kechris}. E.~Pavlov showed that the two
formulations of Kechris's question, with a variable separable Hilbert
space or with $\ell_2$ fixed, are equivalent. For Question~\ref{q:F(X)} the project reports
Hilbert, hence also reflexive, representability of $F(X)$ whenever
every continuous metrizable image of $X$ is separable, in particular
for compact $X$. The case of an arbitrary Tychonoff space is not
covered by this result.

\chapter{Lipschitz-Free Spaces: A Topometric Approach and Group Actions}
\label{s:LipFree}

This chapter is based on our paper \cite{Me-Lip25}.

The \emph{Lipschitz-free space} $\mathcal F(M)$ is a Banach space
canonically associated with a pointed metric space $(M,d,\0)$.
For background see, for example,
\cite{Weaver,Godefroy-Kalton,CDW,GPPR,Petit-Diss,CDT,APS24}
and the references therein.
The canonical isometric embedding of $M$ is also known as the
\emph{Arens--Eells embedding} \cite{AE}. Pestov \cite{Pe-free} calls
$\mathcal F(M)$ the \emph{free Banach space} over $M$.
The connection with classical transportation problems is reflected
in the terminology \emph{transportation cost norm}
\cite{Ost2-Med,Ost2-Anal}, \emph{Kantorovich--Rubinstein norm}
\cite{MPV} and \emph{Kantorovich norm} \cite{Ver}.

In Section~\ref{s:defin} we recall the classical construction.
In Section~\ref{s:Topom} we introduce a topometric version for pointed
topometric spaces $\mathcal M=(M,d,\tau,\0)$. Here $d$ is a finite-valued
lower semicontinuous metric on $(M,\tau)$ and the metric topology
$\tau_d$ refines $\tau$. For the notion of a topometric space, introduced
by Ben Yaacov, see \cite{BenTopom08,BenTopom}. See also
\cite{BBM,BMT17,Zuck}. Typical examples arise by taking the norm metric
together with the weak topology on a Banach space or the weak-star
topology on its dual.

In this chapter $C(M,\tau)$ denotes the space of \emph{all} continuous
real-valued functions on $(M,\tau)$. We write $C_b(M,\tau)$ for its
subspace of bounded functions. In particular, the normed space
\[
 V=\Lip_0(M,d,\tau):=\Lip_0(M,d)\cap C(M,\tau),
 \qquad \|f\|_{\Lip}=\Lip(f),
\]
consists of all $\tau$-continuous $d$-Lipschitz functions vanishing
at $\0$, with no boundedness assumption.
We have a continuous bilinear pairing
$\mathcal F(\mathcal M)\times V\to\R$, $(u,f)\mapsto u(f)$.
For completely regular topometric spaces (Definition~\ref{d:normal}),
Theorem~\ref{t:topomDual}(3) identifies $V$ isometrically with
\[
 \{\psi\in\mathcal F(\mathcal M)^*\colon
                    \psi\circ\delta\in C(M,\tau)\}.
\]
For these spaces Lupini \cite[Theorem~4.2 and Corollary~4.3]{Lupini-Lip}
proved that the correspondence between the evaluation vectors induces
a surjective linear isometry $\mathcal F(M,d)\to\mathcal F(\mathcal M)$.
Thus the full dual is canonically $\Lip_0(M,d)$, and $V$ exhausts
this dual if and only if $\tau=\tau_d$.

For infinite $M$ the classical space $\mathcal F(M,d)$ contains an
isomorphic copy of $\ell_1$ \cite{CDW}, so its dual is nonseparable.
The distinguished subspace $V$ can be separable. For completely regular
topometric spaces this happens precisely when $(M,\tau)$ is compact
metrizable and $d$ is uniformly discrete
\cite[Theorem~3.1]{Lupini-Lip}. For the general case see
\cite[Corollary~5.4]{Lupini-Lip}.
When $(M,\tau)$ is compact, $V$ is complete if and only if $d$ is
bounded (see Remark~\ref{r:BanSteinh}, Example~\ref{e:ForTopometricRevised},
Proposition~\ref{p:compBound} and \cite[Theorem~4.5]{Lupini-Lip}).
Lupini asks for an intrinsic completeness criterion in the general case
\cite[\S11, Problem~1]{Lupini-Lip}. For a criterion in terms of
sequences of continuous Lipschitz functions see Remark~\ref{t:TopomCompleteness}.

Let a topological group $G$ act continuously by isometries on
$(M,d,\0)$, fixing $\0$. The induced linear isometric action
$U_g\delta_x=\delta_{gx}$ on $\mathcal F(M)$ is strongly continuous.
The dual action $(gf)(x)=f(g^{-1}x)$ is weak-star continuous on every
norm-bounded invariant subset of $\Lip_0(M)$. On the bidual the action
is given by $(gp)(f)=p(f\circ g)$, where $(f\circ g)(x)=f(gx)$.

In Section~\ref{s:actions} we study, in particular, the continuity of
the induced action on the \emph{Lipschitz realcompactification}
$M^{\mathcal R}$ \cite{GarMer}. We identify $M^{\mathcal R}$ with
$\overline{\delta(M)}^{w^*}\subseteq\mathcal F(M)^{**}$
(Remark~\ref{r:APS}). For complete $M$ this follows from
\cite[Proposition~2.3]{APS24}. The general case follows by passing
to the completion, since every real Lipschitz function extends uniquely
with the same Lipschitz constant and the evaluations of $M$ are norm
dense among those of its completion.
We give sufficient conditions for joint continuity in
Theorem~\ref{t:positive} and Corollary~\ref{c:TildeCont}.
Lupini gives a scalar criterion for arbitrary groups and a metric
criterion for sequential groups \cite[Theorem~8.3 and Remark~8.4]{Lupini-Lip}.

For a Banach space $V$ let $\Is_{\mathrm{lin}}(V)$ be the group of
all surjective linear isometries of $V$ with the strong operator
topology. Its canonical dual action on the weak-star compact ball
$B_{V^*}$ is continuous.

Throughout this chapter, $G$ denotes a topological group.
By a $G$-space we mean a topological space with a jointly
continuous action of $G$. A compact $G$-space will be called
a \emph{$G$-flow}.

\begin{definition} \label{d:reprG} \cite{Me-FRepres03,GM-survey14}
For a $G$-space $X$ we use Definition~\ref{d:repr} with the
homomorphism convention. A representation $(h,\alpha)$ of $(G,X)$
on $V$ consists of a continuous homomorphism
$h\colon G\to\Is_{\mathrm{lin}}(V)$ and a bounded weak-star
continuous $G$-map $\alpha\colon X\to V^*$. Thus $vg=h(g^{-1})v$
and $(g\varphi)(v)=\varphi(h(g^{-1})v)$.
\end{definition}

For background and applications see \cite{GM-AffComp13,GM-survey14,Gl-YomDin}.
In Section~\ref{s:Repr} we consider representations on $\mathcal F(M)$
induced by continuous homomorphisms $G\to\Is(M)$, where $\Is(M)$ is
the group of all surjective isometries fixing $\0$, with the topology
of pointwise convergence (Lemma~\ref{l:emb} and Definition~\ref{d:RepresFL}).
Every compact $G$-space $X$ admits a proper representation of this kind
with $M=B_{C(X)}$ (Theorem~\ref{t:suff}). Lupini
\cite[Proposition~9.1 and Theorem~9.3]{Lupini-Lip} shows that one can
choose $M$ separable precisely when $X$ is metrizable, and boundedly
compact precisely when $X$ is metrizable and the action is equicontinuous.

In Section~\ref{s:horo} we study the \emph{metric (horo)compactification}
\[
 \mu\colon M\to\widetilde M=\overline{\mu(M)}^{w^*}\subseteq\Lip_0(M),
 \qquad \mu(a)=\mu_a,\quad \mu_a(x)=d(a,x)-d(a,\0).
\]
The resulting representation is injective but need not be proper
(Remark~\ref{r:NotEmb} and Theorem~\ref{t:hori}). For bounded spaces
we also discuss the relation with the Gromov $G$-compactification
(Definition~\ref{d:GromCom}).

Amenability of $G$ is equivalent to the existence of a fixed point in
every nonempty compact affine $G$-flow \cite[Theorem~G.1.7]{BHV}.
We consider related fixed point questions for individual actions
(Questions~\ref{q:ind}(b) and~\ref{q:MetrAmen}).
For a bounded \emph{stable} metric $d$, the compact $G$-flow
$\widetilde M$ is weakly almost periodic (WAP) by Theorem~\ref{t:WAP}(1).
Its weak-star closed convex hull $C=\overline{\operatorname{co}}^{w^*}
(\widetilde M)$ is also WAP. Indeed, restriction to $\widetilde M$
is a linear isometry from the space of continuous affine functions
on $C$ into $C(\widetilde M)$. Thus the orbit of each such function
is relatively weakly compact, since this holds for its restriction.
These functions separate points of $C$, so the assertion follows
from the Stone--Weierstrass theorem and the closed algebra property
of WAP functions.

Applying Fact~\ref{f:measure} to the orbit closure of each $f\in C$,
we see that $\overline{\operatorname{co}}^{w^*}(Gf)$ contains a
$G$-fixed point. Thus every such $f$, in particular every internal
metric functional $\mu_a$, is amenable in the sense of
Definition~\ref{d:affCOMP}(2). This applies to the closed unit ball
of a Banach space with a stable norm in the sense of Krivine--Maurey
\cite{KMa} and every subgroup of its linear isometry group
(Corollary~\ref{c:StableBanach}).

The existence of a fixed point in the \emph{affine horofunction boundary}
$C\setminus\mu(M)$ is a separate question. Lupini
\cite[Corollary~10.3 and Proposition~10.4]{Lupini-Lip} gives examples
in which $\mu_{\0}$ is the only fixed point of $C$. In both examples
$\mu$ fails to be a topological embedding. For the role of the
embedding hypothesis raised in \cite[Remark~10.5 and \S11(3)]{Lupini-Lip},
see Question~\ref{q:MetrAmen} and the application of
Proposition~\ref{p:horo-fixed} below.
For the answer to his question on the extreme points of $C$ for
$M=B_{\ell_1(\Gamma)}$ \cite[\S11(3)]{Lupini-Lip}, see the discussion
following Question~\ref{q:MetrAmen}.

\section{Lipschitz-free Banach spaces}
\label{s:defin}

We recall some well-known facts about Lipschitz-free spaces.
Let $M$ be a nonempty set. A \textit{molecule} on $M$ is a formal finite sum
\[
 m=\sum_{i=1}^n c_i(x_i-y_i),\qquad x_i,y_i\in M,\quad c_i\in\R.
\]
We identify sums having the same coefficient at each point of $M$.
Equivalently, a molecule is a finitely supported function $m\colon M\to\R$
such that $\sum_{x\in M}m(x)=0$. Indeed, for any $a\in M$ we have
$m=\sum_{x\in M}m(x)(x-a)$. Denote by $\Mol(M)$ the real vector space
of all molecules on $M$.

For a pseudometric $d$ on $M$ put
\[
 \|m\|_d=\inf\Bigl\{\sum_{i=1}^n |c_i|d(x_i,y_i)\colon
               m=\sum_{i=1}^n c_i(x_i-y_i)\Bigr\},
\]
where the infimum is taken over all finite decompositions of $m$.
Scaling and concatenating decompositions give a seminorm. For every
real-valued $1$-Lipschitz function $u$ we have
\[
 \Bigl|\sum_{x\in M}m(x)u(x)\Bigr|\le\|m\|_d .
\]
If $d$ is a metric and $m\ne0$, choose $a$ in the support of $m$ and
$r>0$ smaller than the distance from $a$ to the remaining support points.
For $u(x)=\max\{0,r-d(a,x)\}$ the left hand side equals $r|m(a)|>0$.
Conversely, if $x\ne y$ and $d(x,y)=0$, then $x-y$ is a nonzero
molecule of seminorm zero.
Thus $\|\cdot\|_d$ is a norm iff $d$ is a metric. From now on we
assume that $d$ is a metric. The \textit{Arens--Eells normed space}
$(\Mol(M),\|\cdot\|_d)$ has as its completion the
\textit{Lipschitz-free space} $\mathcal F(M)$.
The norm, also called the \textit{Kantorovich--Rubinstein norm},
plays an important role in transportation problems
\cite{Ver,MPV,Ost2-Med,Ost2-Anal}.

Let $(M,d,\0)$ be a pointed metric space. Put
\[
 \delta\colon M\to\Mol(M),\qquad \delta(x)=\delta_x:=x-\0 .
\]
Then $\delta_{\0}=0$ and the vectors $\delta_x$, $x\ne\0$, form a
Hamel basis of $\Mol(M)$. Indeed, the expansion
\[
 m=\sum_{x\in M}m(x)x=\sum_{x\ne\0}m(x)\delta_x
\]
is unique by comparison of the coefficients at the points $x\ne\0$.
For a Banach space $V$, let $\Lip_0(M,V)$ denote the space of all
Lipschitz maps $f\colon M\to V$ with $f(\0)=0_V$, endowed with the norm
$\|f\|_{\Lip}=\Lip(f)$, the least Lipschitz constant of $f$.
We write $\Lip_0(M)=\Lip_0(M,\R)$. Every real function $f$ vanishing
at $\0$ defines a linear functional on $\Mol(M)$ by
\[
 \langle m,f\rangle=\sum_{x\in M}m(x)f(x)
                  =\sum_{i=1}^n c_i\bigl(f(x_i)-f(y_i)\bigr).
\]
It extends continuously to $\mathcal F(M)$ precisely when $f$ is Lipschitz,
as follows from the next fact.

\begin{fact} \label{f:facts}
Let $(M,d,\0)$ be a pointed metric space.
\begin{enumerate}
\item $\mathcal F(M)^*=\Lip_0(M)$ isometrically, via
      $F\mapsto (x\mapsto F(\delta_x))$.
\item On norm-bounded subsets of $\Lip_0(M)$ the weak-star topology
      coincides with the topology of pointwise convergence on $M$.
\item The norm $\|\cdot\|_d$ is the largest seminorm $p$ on $\Mol(M)$
      satisfying $p(\delta_x-\delta_y)\le d(x,y)$ for all $x,y\in M$.
      In fact, $\|\delta_x-\delta_y\|_d=d(x,y)$, so $\delta$ is an
      isometric embedding.
\item \emph{(Universal property)} For every Banach space $V$ and
      $f\in\Lip_0(M,V)$ there is a unique bounded linear map
      $T_f\colon\mathcal F(M)\to V$ with $T_f\circ\delta=f$.
      Moreover, $\|T_f\|=\|f\|_{\Lip}$.
\item \emph{(Canonical linearization)} Let
      $f\colon(M_1,d_1,\mathbf{0}_1)\to(M_2,d_2,\mathbf{0}_2)$ be
      Lipschitz and suppose that $f(\mathbf{0}_1)=\mathbf{0}_2$.
      There is a unique bounded linear map
      $\bar f\colon\mathcal F(M_1)\to\mathcal F(M_2)$ such that
      $\bar f\circ\delta_1=\delta_2\circ f$.
      Moreover, $\|\bar f\|=\|f\|_{\Lip}$.
\end{enumerate}
\end{fact}

\begin{proof}
(3) Since $x-y=\delta_x-\delta_y$, every seminorm $p$ as in (3)
is bounded above on $m$ by the cost of every decomposition of $m$.
Hence $p(m)\le\|m\|_d$. The one-term decomposition gives
$\|\delta_x-\delta_y\|_d\le d(x,y)$. Testing against
$u(z)=d(z,y)-d(\0,y)$ gives the reverse inequality.

(4) On $\Mol(M)$ put $T_fm=\sum_x m(x)f(x)$. For every decomposition,
\[
 \|T_fm\|\le\Lip(f)\sum_i |c_i|d(x_i,y_i).
\]
Taking the infimum gives the required bound. By completeness of $V$
and density of $\Mol(M)$ we obtain a unique continuous linear extension.
Since $T_f\delta_x=f(x)$, part (3) gives $\Lip(f)\le\|T_f\|$.

(1) Apply (4) with $V=\R$. Conversely, by (3) each
$F\in\mathcal F(M)^*$ gives a function $f(x)=F(\delta_x)$ in $\Lip_0(M)$.
Then $F=T_f$ by density. In particular, $\Lip_0(M)$ is a Banach space.

(2) Weak-star convergence implies convergence on all $\delta_x$.
Conversely, if a net $f_i$ converges pointwise to $f$ in a set of norm
bound $R$, it converges on every molecule. For $v\in\mathcal F(M)$ and
$m\in\Mol(M)$ we have
\[
 |\langle v,f_i-f\rangle|
 \le |\langle m,f_i-f\rangle|+2R\|v-m\|.
\]
Now use density.

(5) Apply (4) to $\delta_2\circ f$ and use (3) for $M_2$.
\end{proof}

\begin{remark} \label{r:NORM}
Via the canonical embedding into the bidual we identify
$\mathcal F(M)$ with the norm-closed linear span of the evaluations
$\delta_x(f)=f(x)$ in $\Lip_0(M)^*$. Thus
$\|v\|=\sup_{f\in B_{\Lip_0(M)}}|v(f)|$.
The weak-star topology of $\Lip_0(M)^*$ induces precisely the
weak topology on $\mathcal F(M)$, since $\mathcal F(M)^*=\Lip_0(M)$.
\end{remark}

\begin{prop} \label{p:w=n}
Let $(M,d,\0)$ be a pointed metric space.
\begin{enumerate}
\item $\delta\colon M\to(\mathcal F(M),\text{weak})$ is a topological
      embedding. Hence the weak and norm topologies coincide on $\delta(M)$.
\item $\delta\colon M\to(\Lip_0(M)^*,w^*)$ is a topological embedding.
      Hence the weak-star and norm topologies coincide on $\delta(M)$
      in $\mathcal F(M)^{**}$.
\end{enumerate}
\end{prop}

\begin{proof}
(1) The isometry $\delta$ is weakly continuous. For each $a\in M$
the triangle inequality gives $\mu_a\in\Lip_0(M)$, where
$\mu_a(x)=d(a,x)-d(a,\0)$. Since
\[
 \langle\delta_x-\delta_a,\mu_a\rangle=d(x,a),
\]
the image of every open ball about $a$ is relatively weakly open
in $\delta(M)$. This proves (1).

(2) Apply Remark~\ref{r:NORM} to (1).
\end{proof}

For complete $M$, see \cite[Proposition~1.2.1 and Corollary~1.2.3]{Petit-Diss}.
Proposition~\ref{p:w=n} requires no completeness assumption.
In fact, in $\mathcal F(M)$ we always have
\[
 \overline{\delta(M)}^{\,w}=\overline{\delta(M)}^{\,\|\cdot\|}.
\]
To see this, suppose that $\delta_{x_i}\to v$ weakly in $\mathcal F(M)$.
Given $\varepsilon>0$, take $m\in\Mol(M)$ with $\|v-m\|<\varepsilon$.
Let $A$ be a finite set containing $\0$ and the support of $m$.
The function $u=d(\cdot,A)$ belongs to the unit ball of $\Lip_0(M)$,
and $\langle m,u\rangle=0$. Hence
\[
 \lim_i d(x_i,A)=\langle v-m,u\rangle<\varepsilon.
\]
Each $d(x_i,a)$, $a\in A$, has a limit by testing against $\mu_a$.
Since $A$ is finite, the minimum of these limits is less than
$\varepsilon$. Choose $a\in A$ attaining it. By weak lower semicontinuity
of the norm,
\[
 \|v-\delta_a\|\le\liminf_i\|\delta_{x_i}-\delta_a\|
                  =\lim_i d(x_i,a)<\varepsilon.
\]
This proves the inclusion in the norm closure. The reverse inclusion
is immediate. The common closure is isometric to the metric completion
of $M$. In particular, $\delta(M)$ is weakly closed in $\mathcal F(M)$
if and only if $M$ is complete.

\section{Topometric spaces and their Lipschitz-free spaces}
\label{s:Topom}

For a pointed metric space $(M,d,\0)$, Proposition~\ref{p:w=n}(2)
identifies $M$ with the subspace $\delta(M)$ of $\Lip_0(M,d)^*$
equipped with the weak-star topology.
On $\overline{\delta(M)}^{\,w^*}$ the norm distance is weak-star
lower semicontinuous, being a supremum of continuous functions.
If $d$ is bounded, then $\delta(M)$ is norm bounded and its weak-star
closure is compact.

Conversely, Jayne, Namioka and Rogers \cite[Theorem~2.1]{JNR90}
proved that every compact space $(K,\tau)$ with a bounded lower
semicontinuous metric $d$ embeds into the dual of a Banach space
so that the norm distance induces $d$ and the weak-star topology
induces $\tau$. Raja \cite[Theorem~2.3]{Raja24} gave a simpler proof
and pointed out the connection with Lipschitz-free spaces.
In Theorem~\ref{t:topomDual} we obtain such an embedding for completely
regular topometric spaces, allowing the predual to be a normed space.

Recall that a metric $d$ on $(M,\tau)$ is lower semicontinuous if
$\{(x,y)\in M\times M\colon d(x,y)\leq c\}$ is closed in $M\times M$
for every $c\geq 0$.

A \emph{topometric space}, as introduced by I. Ben Yaacov
\cite{BenTopom08,BenTopom}, is a triple $\mathcal M=(M,d,\tau)$,
where $\tau$ is a Hausdorff topology, $d$ is a lower semicontinuous
metric and $\tau\subseteq\tau_d$. In this section we allow arbitrary
Hausdorff topologies unless further assumptions are stated.
Ben Yaacov allows extended metrics in \cite{BenTopom}.
Here $d$ is finite-valued throughout.

One of the original motivations for this notion was the space of
types in continuous logic. For further examples and applications see
\cite{BenTopom08,BenTopom,BBM,BMT17,Zuck}. In particular, every subset
of a dual Banach space with the norm metric and the weak-star topology
is a topometric space.

Let $\mathcal M=(M,d,\tau,\0)$ be a pointed topometric space.
Following the approach of Remark~\ref{r:NORM}, put
\[
 V:=\Lip_0(M,d,\tau)=\Lip_0(M,d)\cap C(M,\tau),
 \qquad \|f\|_{\Lip}:=\Lip(f).
\]
As in the introduction to this chapter, the functions in $V$ need
not be bounded. For $x\in M$ define $\delta_x(f):=f(x)$, $f\in V$.
Since $|f(x)|\leq d(x,\0)\|f\|_{\Lip}$, we have $\delta_x\in V^*$.
Thus we obtain the map
\[
 \delta\colon M\to V^*,\qquad \delta(x):=\delta_x,\qquad \delta_{\0}=0.
\]

\begin{definition} \label{d:topomLF}
	Let $\mathcal{M} = (M, d, \tau, \mathbf{0})$ be a pointed topometric space. The \emph{\textbf{topometric Lipschitz-free space}} associated with $\mathcal{M}$ is defined as the norm-closed linear span
	\begin{equation} \label{eq:topo-alt}
		\mathcal{F}(\mathcal{M}) :=
 \overline{\operatorname{span}\delta(M)}^{\,\|\cdot\|}\subseteq V^*,
	\end{equation}
where $V$ is as above. We use the pairing $\langle v,f\rangle=v(f)$.
For every $v\in\mathcal F(\mathcal M)$ we have
	\begin{equation} \label{eq:NewNorm}
 \|v\|=\sup_{f\in B_V}|\langle v,f\rangle|=\sup_{f\in B_V}v(f).
	\end{equation}
An alternative name for $\mathcal F(\mathcal M)$ might be
\emph{the topometric Arens--Eells space}.

	In the special case where the topology $\tau$ coincides with the metric topology induced by $d$, we recover the classical Lipschitz-free space $\mathcal{F}(M,d)$, as described in Remark~\ref{r:NORM}.
\end{definition}

\smallskip

\noindent
Recall the notion of a \textit{completely regular} topometric space
introduced by Ben Yaacov~\cite[Definition~2.3]{BenTopom}.

\begin{definition} [\cite{BenTopom}] \label{d:normal}
	A topometric space $\mathcal{M} = (M, d, \tau)$ is said to be \textbf{completely regular} if the family of all $\tau$-continuous 1-Lipschitz functions
	\[
	C_{L1}(M) := \left\{ f \in C(M,\tau) : |f(x) - f(y)| \leq d(x,y) \ \text{for all } x, y \in M \right\}
	\]
	is \emph{sufficient} for $\mathcal{M}$, in the sense that the following two conditions are satisfied:
	\begin{enumerate}
 \item For every $\tau$-closed set $F\subseteq M$ and $x_0\notin F$
 there exist $f\in C_{L1}(M)$ and $a,b\in\R$ with $a\ne b$ such that
 $f(x_0)=a$ and $f(y)=b$ for every $y\in F$.

		\item For every pair $x_1, x_2 \in M$, the metric $d$ satisfies
		\[
		d(x_1, x_2) = \sup\left\{ |f(x_1) - f(x_2)| : f \in C_{L1}(M) \right\}.
		\]
	\end{enumerate}
\end{definition}

In the pointed case the family
$B_V=\{f-f(\0):f\in C_{L1}(M)\}$ is still sufficient, since
subtracting a constant preserves both conditions.

\begin{remark} \label{r:TopomExamples}
	Completely regular topometric spaces form a rich and useful class that is closed under taking subspaces. We list below several notable examples, as discussed in~\cite{BenTopom,BBM,BMT17,Zuck}:
	\begin{enumerate}
		\item (\emph{Classical case}) $(M,d)$ is a metric space and $\tau$ is the topology induced by $d$.

		\item Every subset of a normed space  equipped with the norm metric and the weak topology.

		\item Every subset in the dual of a normed space with its dual norm and the weak-star topology.

 \item The Samuel compactification $S(M)$ of a bounded metric space
 $(M,d)$ with its compact topology and the metric
 \[
  \partial(u,v):=\sup\{|\widehat f(u)-\widehat f(v)|\colon
                       f\in C_{L1}(M)\},
 \]
 where $\widehat f$ is the continuous extension of $f$ to $S(M)$
 (see \cite[\S2]{BMT17}).

		\item Topometric spaces $(K,d,\tau)$ where $(K,\t)$ is compact (or more generally, any \emph{normal topometric space} in the sense of~\cite{BenTopom}).

		\item (\emph{Topometric groups}) The triplet $(G,d_u,\t)$, where $(G,\tau)$ is a metrizable topological group, $d_L$ is a compatible left-invariant bounded metric on $(G,\tau)$ and
		\[
		d_u(g_1,g_2) := \sup \{ d_L(g_1 h, g_2 h) : h \in G \}.
		\]
	\end{enumerate}
For (2) and (3), continuous linear coordinates of norm at most one
recover the norm distance. A basic neighborhood of a point $x$
is given by finitely many inequalities $|f_j(y)-f_j(x)|<\varepsilon$,
with the $f_j$ chosen among these coordinates.
The function $\min\{\varepsilon,\max_j|f_j(y)-f_j(x)|\}$ separates
$x$ from the complement of the neighborhood.
For (6), observe that $d_L\leq d_u$. The functions
$g\mapsto d_L(gh,a)$, $h,a\in G$, are continuous and $1$-Lipschitz
for $d_u$. Their differences of values recover $d_u$ by taking
$a=g_1h$. Distances to nonempty closed sets for $d_L$ separate points
from closed sets.
\end{remark}

\begin{theorem} \label{t:topomDual}
Let $\mathcal M=(M,d,\tau,\0)$ be a pointed completely regular
topometric space and $V=\Lip_0(M,d,\tau)$. Then
\begin{enumerate}
\item The evaluation map $\delta\colon M\to\mathcal F(\mathcal M)
\subseteq V^*$ is
\begin{enumerate}
 \item an isometric embedding for $d$ and the norm metric,
 \item a topological embedding for $\tau$ and the weak-star
 topology $\sigma(V^*,V)$.
\end{enumerate}
\item The family $(\delta_x)_{x\in M\setminus\{\0\}}$ is linearly
independent.
\item Put
\[
 \mathcal F(\mathcal M)^*_\tau
 :=\{\psi\in\mathcal F(\mathcal M)^*\colon\psi\circ\delta\in C(M,\tau)\}.
\]
Then we have a natural linear isometric isomorphism
\begin{equation} \label{eq:form}
 T\colon\mathcal F(\mathcal M)^*_\tau\to V,\qquad
 T(\psi)=\psi\circ\delta.
\end{equation}
\end{enumerate}
\end{theorem}
\begin{proof}
(1) By Definitions~\ref{d:normal}(2) and~\ref{d:topomLF},
\[
 \|\delta_x-\delta_y\|=\sup_{f\in B_V}|f(x)-f(y)|=d(x,y).
\]
The map $\delta$ is weak-star continuous since $\delta_x(f)=f(x)$
for every $f\in V$. By Definition~\ref{d:normal}(1), $B_V$ separates
points from closed sets, so these coordinates generate $\tau$.

\smallskip
(2) Let $A$ be a finite subset of $M\setminus\{\0\}$ and $x\in A$.
By the same separation property there exists $f\in B_V$ separating $x$ from
$\{\0\}\cup(A\setminus\{x\})$. The constant value on this finite
set is zero since $f(\0)=0$. Applying any relation
$\sum_{y\in A}c_y\delta_y=0$ to $f$ gives $c_x f(x)=0$.
Thus $c_x=0$ for every $x\in A$.

\smallskip
(3) By (1)(a), $T$ is a contraction. For $f\in V$ define
\[
 I(f)(v):=v(f)\qquad (v\in\mathcal F(\mathcal M)).
\]
Then $\|I(f)\|\leq\|f\|_{\Lip}$ and $I(f)\circ\delta=f$.
Hence $I(f)\in\mathcal F(\mathcal M)^*_\tau$ and $TI(f)=f$.
For $\psi\in\mathcal F(\mathcal M)^*_\tau$, the functionals
$IT(\psi)$ and $\psi$ agree on $\delta(M)$ and therefore on
$\mathcal F(\mathcal M)$ by linearity and density.
Thus $I$ and $T$ are mutually inverse contractions.
\end{proof}

For a completely regular topometric space, $\mathcal F(\mathcal M)$
is separable if and only if $(M,d)$ is separable. Indeed, $\delta$
is an isometry and $\delta(M)$ has dense linear span.

\begin{remark} \label{r:converseTOPOM}
A topometric space is completely regular if and only if it embeds
isometrically and homeomorphically into the dual of a normed space
with the norm metric and the weak-star topology. This follows from
Theorem~\ref{t:topomDual}(1) and Remark~\ref{r:TopomExamples}(3).
The normed space need not be complete, as illustrated below.
\end{remark}

\begin{ex}[Compact topometric space with unbounded metric] \label{ex:NotBounded}
	Let $K = \{0\} \cup \{\frac{1}{n}: n \in \N\}$ with its compact topology. Consider on $K$ the metric $d$ induced from the natural bijection $K \to \{0\} \cup \N$. That is, $d(\frac{1}{n},\frac{1}{m})=|n-m|$  and $d(0,\frac{1}{n})=n$ for every $n,m \in \N$.
Then $\mathcal M=(K,d,\tau,0)$ is a pointed topometric space with
compact topology $\tau$ and unbounded metric $d$.
\end{ex}

For a normed space $V$ with completion $\widetilde V$, identify
$V^*=\widetilde V{}^*$ by continuous extension. Then
$\sigma(V^*,V)\subseteq\sigma(V^*,\widetilde V)$, with equality
on norm-bounded sets by density, as in Fact~\ref{f:facts}(2).
If $V$ is incomplete the inclusion is strict, since the continuous
linear functionals for $\sigma(V^*,V)$ are precisely the evaluations
at elements of $V$.

\begin{remark} \label{r:BanSteinh}
Let $\mathcal M=(K,d,\tau,0)$ be as in Example~\ref{ex:NotBounded}
and put $V=\Lip_0(K,d,\tau)$. By Remark~\ref{r:TopomExamples}(5)
and Theorem~\ref{t:topomDual}(1), $\delta(K)$ is
$\sigma(V^*,V)$-compact and $\|\delta_{1/n}\|=n$.
It cannot be $\sigma(V^*,\widetilde V)$-compact, since the uniform
boundedness principle applied to $\widetilde V$ would then imply
norm boundedness. Thus the two topologies differ even on $\delta(K)$.

In particular, $V$ is incomplete and its isometric image in
$\mathcal F(\mathcal M)^*$ is proper (Theorem~\ref{t:topomDual}(3)).
Here the uniform boundedness principle fails even for a weak-star
compact family of functionals on $V$.
\end{remark}

For any pointed topometric space $\mathcal M$, let
$V=\Lip_0(M,d,\tau)$ and $E=\mathcal F(\mathcal M)$.
The continuous bilinear pairing
\[
 w\colon E\times V\to\R,\qquad w(v,f)=\langle v,f\rangle:=v(f)
\]
separates points on both sides. In fact the map
$I\colon V\to E^*$, $I(f)(v)=v(f)$, is always isometric.
Indeed, $\|I(f)\|\leq\|f\|_{\Lip}$ and
\[
 |f(x)-f(y)|\leq\|I(f)\|\cdot\|\delta_x-\delta_y\|
             \leq\|I(f)\|\cdot d(x,y).
\]
By~(\ref{eq:NewNorm}), the annihilator of $I(V)$ in $E$ is zero.
Hence $I(V)$ is weak-star dense in $E^*$.

In \cite[Question~3.9]{Me-Lip25} I asked when $I$ is surjective for
completely regular topometric spaces. Lupini
\cite[Lemma~4.1, Theorem~4.2 and Corollary~4.3]{Lupini-Lip}
answered this question under the weaker assumption of distance recovery.

\begin{thm}  \label{q:topometric}  (Lupini \cite{Lupini-Lip})
Let $\mathcal M=(M,d,\tau,\0)$ be a pointed topometric space satisfying
condition~(2) of Definition~\ref{d:normal}. Then
$I\colon\Lip_0(M,d,\tau)\to\mathcal F(\mathcal M)^*$ is surjective
iff $\tau=\tau_d$. Moreover, the correspondence between evaluation
vectors extends to a surjective linear isometry
\[
 J\colon\mathcal F(M,d)\longrightarrow\mathcal F(\mathcal M),
 \qquad J(\delta_x)=\delta_x.
\]
\end{thm}

\smallskip

In \cite[Question~3.10]{Me-Lip25} I asked when
$V=\Lip_0(M,d,\tau)$ is separable and when it is complete.
For completeness see Proposition~\ref{p:compBound}.

Lupini answered the separability question.
If continuous Lipschitz functions separate points from closed sets
as in Definition~\ref{d:normal}(1), then
$V$ is separable if and only if $(M,\tau)$ is compact metrizable
and $d$ is uniformly discrete
\cite[Theorems~2.1 and~3.1]{Lupini-Lip}.
Here uniform discreteness means that $d(x,y)\geq\eta$ for all
distinct $x,y$, for some $\eta>0$.

\begin{remark} \label{r:Pet}
For related work on natural preduals of $\mathcal F(M)$ see
\cite[\S3]{GPPR}. For the lower semicontinuous metric on the
Lipschitz realcompactification and a transportation duality theorem
under additional hypotheses see \cite[Proposition~2.4 and
Theorem~4.3]{APS24}. I am grateful to M. C\'uth and C. Petitjean
for pointing out these references to me.
\end{remark}

\begin{cor} \label{c:w=n}
Let $\mathcal M=(M,d,\tau,\0)$ be a pointed completely regular
topometric space. On every norm-bounded subset of $V=\Lip_0(M,d,\tau)$
the topology $\sigma(V,\mathcal F(\mathcal M))$ coincides with
the topology of pointwise convergence on $M$.
\end{cor}
\begin{proof}
Apply the density argument in the proof of Fact~\ref{f:facts}(2)
to $\operatorname{span}\delta(M)\subseteq\mathcal F(\mathcal M)$.
\end{proof}

\begin{example} \label{e:measures}
Let $K$ be compact Hausdorff and give $M=B_{C(K)}$ the norm
metric $d$ and the weak topology $\tau_w$ (Remark~\ref{r:TopomExamples}(2)).
Restriction defines a linear isometry
$j\colon C(K)^*\to\Lip_0(M,d,\tau_w)$, since
$\|\mu\|=\sup_{x\in M}|\mu(x)|\leq\Lip(j(\mu))\leq\|\mu\|$.
For $x\ne y$ in $M$, Hahn--Banach gives $\mu\in B_{C(K)^*}$
with $\mu(x-y)=d(x,y)$. Thus $j(\mu)$ attains the supremum
in~(\ref{eq:NewNorm}) for $\delta_x-\delta_y$.
See also Lemma~\ref{l:PK-embedding}.
\end{example}

For compact topometric spaces $(M,d,\tau)$ the supremum
in~(\ref{eq:NewNorm}) is attained for every finitely supported molecule.
Indeed, let $A$ be a finite subset of $M$ containing the support of
the molecule and $\0$. The corresponding pairing attains its maximum
on the compact unit ball of $\Lip_0(A,d)$. By a theorem of
E.~Matou{\accent20 s}kov\'a~\cite[Corollary~2.5]{Matouskova00}
(see also \cite[Theorem~2.2]{Raja24}), a maximizing
function on $A$ admits a $\tau$-continuous $1$-Lipschitz extension
to $M$. This extension attains the desired supremum.

\begin{remark} \label{r:nonattainment}
For an arbitrary vector the supremum in~(\ref{eq:NewNorm}) need
not be attained. Give $M=\{0\}\cup\{1/n:n\in\N\}$ its usual compact
topology, the discrete metric of diameter one and base point $0$.
Put $v=\sum_{n\geq1}2^{-n}\delta_{1/n}$. Then $\|v\|\leq1$.
The characteristic functions of $\{1,1/2,\ldots,1/N\}$ belong to
$B_V$ and give $v(\ch_{\{1,1/2,\ldots,1/N\}})=1-2^{-N}$.
Thus $\|v\|=1$. If $v(f)=1$ for some $f\in B_V$, then $f(1/n)=1$
for every $n$, contradicting continuity at $0$.
\end{remark}

\sk
\begin{theorem}[Universal property for topometric Lipschitz-free spaces]
\label{t:univ}
Let $\mathcal M=(M,d,\tau,\0)$ be a pointed completely regular
topometric space and $V$ a Banach space. Every Lipschitz map $f\colon (M,d)\to V$ with $f(\0)=0$
admits a unique bounded linear map
$L_f\colon\mathcal F(\mathcal M)\to V$ with $L_f\circ\delta=f$.
Moreover, $\|L_f\|=\|f\|_{\Lip}$.
\end{theorem}
\begin{proof}
Via the isometry $J$ of Theorem~\ref{q:topometric} this is
Fact~\ref{f:facts}(4), with $L_f=T_f J^{-1}$.
\end{proof}

\begin{theorem}[Canonical linearization] \label{t:CanLinTopom}
Let $\mathcal M_i:=(M_i,d_i,\tau_i,\mathbf{0}_i)$, $i=1,2$,
be pointed completely regular topometric spaces.
Let $f\colon(M_1,d_1)\to(M_2,d_2)$ be Lipschitz with
$f(\mathbf{0}_1)=\mathbf{0}_2$.
Then there exists a unique continuous linear map
$L_f\colon\mathcal F(\mathcal M_1)\to\mathcal F(\mathcal M_2)$
such that $L_f\circ\delta_1=\delta_2\circ f$.
Moreover, $\|L_f\|=\|f\|_{\Lip}$.
\end{theorem}
\begin{proof}
Apply Theorem~\ref{q:topometric} to both spaces and use
Fact~\ref{f:facts}(5).
\end{proof}

In both theorems distance recovery (Definition~\ref{d:normal}(2))
suffices. No continuity with respect to the given topologies is needed.

\begin{remark}\label{r:admissible-Lip}
For an arbitrary pointed topometric space the conclusion of
Theorem~\ref{t:univ} still holds if $f$ is \emph{$W$-admissible}
for some norming subspace $W\subseteq V^*$. This means that
$w\circ f$ is $\tau$-continuous for every $w\in W$ and
$\|v\|=\sup_{w\in B_W}|w(v)|$. Indeed, for $u=\sum_i c_i\delta_{x_i}$
we have
\[
 \Big\|\sum_i c_i f(x_i)\Big\|
 =\sup_{w\in B_W}|u(w\circ f)|\leq\|u\|\cdot\|f\|_{\Lip}.
\]
Thus $L_f$ is well defined on the span of $\delta(M)$ and extends
by density. The reverse inequality follows from
$\|\delta_x-\delta_y\|\leq d(x,y)$.
\end{remark}

\sk
\begin{example} \label{e:ForTopometricRevised} \cite[Example 3.17]{Me-Lip25}
 Consider the compact topometric space $\mathcal M=(M,d,\tau,0)$
of Example~\ref{ex:NotBounded}. Write $p_0=0$ and $p_n=1/n$ for
$n\geq 1$, so that $d(p_n,p_m)=|n-m|$. Then
\begin{enumerate}
\item $\Lip_0(\mathcal M)$ is separable and incomplete. More precisely,
\[
 \Lip_0(\mathcal M)=\{a\in c_0(\N_0)\colon a_0=0\},
 \qquad \|a\|_{\Lip}=\sup_{n\geq 0}|a_{n+1}-a_n|.
\]
\item $\mathcal F(\mathcal M)$ is linearly isometric to $\ell^1$.
\end{enumerate}
\end{example}
\begin{proof}
(1) Continuity means $a_n=f(p_n)\to a_0=0$. Telescoping gives the
norm formula, so $\Delta a=(a_{n+1}-a_n)_{n\geq0}$ embeds the space
isometrically into $c_0$. Incompleteness follows from
Remark~\ref{r:BanSteinh}.

(2) By Theorem~\ref{q:topometric} we may work in $\mathcal F(\N_0)$.
The vectors $\delta_{n+1}-\delta_n$ span a dense subspace and
form the usual $\ell_1$ basis, since their values on $B_{\Lip_0(\N_0)}$
run through all sequences in $[-1,1]^{\N_0}$ by taking partial sums.
\end{proof}

\begin{exer}\label{ex:diff-completion}
In Example~\ref{e:ForTopometricRevised} determine the range of
$\Delta$. Show that the completion of $\Lip_0(M,d,\tau)$ is
linearly isometric to $c_0$, although $\mathcal F(\mathcal M)$
is linearly isometric to $\ell_1$.
\end{exer}

\begin{prop} \label{p:compBound}
If $\mathcal M=(M,d,\tau,\0)$ is a pointed topometric space with
compact $\tau$ and bounded $d$, then $\Lip_0(M,d,\tau)$ is complete.
\end{prop}
\begin{proof}
Let $(f_n)$ be a Cauchy sequence in $\Lip_0(M,d,\tau)$.
It converges in the Banach space $\Lip_0(M,d)$ to some $f$.
Since $f_n(\0)=f(\0)=0$, we have
\[
 \|f_n-f\|_\infty\leq\operatorname{diam}_d(M)\|f_n-f\|_{\Lip}\to 0.
\]
Hence $f$ is $\tau$-continuous.
\end{proof}

\smallskip

The proof uses only boundedness of $d$. In general, for
$V=\Lip_0(M,d,\tau)$, the evaluation map $\delta\colon M\to V^*$
induces on $M$ the pseudometric
\[
 d_V(x,y):=\|\delta_x-\delta_y\|_{V^*}
 =\sup_{f\in B_V}|f(x)-f(y)|\leq d(x,y),\qquad x,y\in M.
\]
For compact $(M,\tau)$ the converse to Proposition~\ref{p:compBound}
also holds. Indeed, $d_V=d$ by Remark~\ref{r:TopomExamples}(5)
and Theorem~\ref{t:topomDual}(1)(a), so it suffices to take $M$
itself in the following result.

In connection with the completeness question raised in
\cite[Question~3.10]{Me-Lip25}, Lupini
\cite[Theorem~4.5]{Lupini-Lip} proved that if $V$ is complete,
then every $\tau$-compact subset of $M$ is
$d_V$-bounded. The converse holds if $\mathcal M$ is
\emph{Lipschitz-$k_{\R}$}, in the sense that every real-valued
$d$-Lipschitz function whose restriction to each $\tau$-compact
subset is continuous is $\tau$-continuous.

Let $M_V:=M/\{d_V=0\}$ be the metric quotient and $\tau_V$ the
initial topology on $M_V$ generated by the functions induced by $V$.
On the effective reflection, the analogous assertion uses
$\tau_V$-compact subsets of $M_V$ and the Lipschitz-$k_{\R}$
hypothesis there \cite[Corollary~5.5]{Lupini-Lip}.
Boundedness of $d_V$ on all of $M$ suffices without this hypothesis
\cite[Proposition~6.1]{Lupini-Lip}.

\begin{remark}\label{t:TopomCompleteness} \AIproofmark[OpenAI Codex]
For an arbitrary pointed topometric space, $V$ is complete iff
for every $x\in M$ and every sequence of $\tau$-continuous
$1$-Lipschitz functions $u_n\colon M\to\R$ vanishing at $x$, some
$\tau$-neighborhood $U$ of $x$ satisfies $|u_n(y)|<2^n$ for all
$y\in U$ and $n\geq1$.

Indeed, if $V$ is complete, the series
$h=\sum_{n\geq1}2^{-n}(|u_n|-|u_n(\0)|)$ converges in $V$.
Take $U=\{y:h(y)-h(x)<1\}$, since
$h(y)-h(x)=\sum_{n\geq1}2^{-n}|u_n(y)|$.

Conversely, let a Cauchy sequence in $V$ converge to $f$ in
$\Lip_0(M,d)$. Pass to a subsequence $(f_n)$ with
$\|v_n\|_{\Lip}\leq4^{-n}$, where $v_n=f_{n+1}-f_n$.
At each $x$ apply the condition to $u_n=4^n(v_n-v_n(x))$.
Then $\sum_n(v_n-v_n(x))$ converges uniformly on $U$ by comparison
with $\sum_n2^{-n}$. Adding $f_1-f_1(x)$ gives $f-f(x)$ there,
so $f$ is continuous at $x$.
\end{remark}

\begin{example}\label{e:DensityZero}
Even for a completely regular topometric space, $d_V$-boundedness
of every $\tau$-compact subset need not imply completeness of $V$.
On $M=\{\0\}\cup\N$ take the star metric of
\cite[Example~6.2]{Lupini-Lip}, $d(\0,n)=n$ and $d(m,n)=m+n$
for distinct positive integers. Isolate the integers and take as
neighborhoods of $\0$ the complements of sets of natural density zero.
For $f(\0)=0$ we have $\Lip(f)=\sup_n |f(n)|/n$.
The continuous functions $\pm n\ch_{\{n\}}$ and
$m\ch_{\{m\}}-n\ch_{\{n\}}$ recover all distances, so $d$ is lower
semicontinuous. Singletons in $\N$ and closed sets missing $\0$
are clopen, and their characteristic functions give the required
separation.

Every infinite subset of $\N$ contains a sequence $n_j>j^2$
with $n_j$ strictly increasing. Its range is closed and discrete
in $M$, being of density zero. Thus every compact subset is finite.
Yet $\ch_{\{1,\ldots,k\}}\in V$ converges in Lipschitz norm to the
discontinuous function $\ch_{\N}$, with error $1/(k+1)$.
\end{example}

Under what weaker hypotheses than the Lipschitz-$k_{\R}$ condition
does $d_V$-boundedness of all compact subsets suffice for completeness?\openquestionintext{q:topom-complete}{\S\ref*{s:Topom}}{completeness of $\Lip_0(M,d,\tau)$ beyond Lipschitz-$k_{\R}$}
See \cite[\S11, Problem~1]{Lupini-Lip}.

\section{Induced linear isometric group actions}
\label{s:actions}

We use Definition~\ref{d:comp}(2) for $G$-compactifications.
Recall from the proof of Fact~\ref{GRS} that the evaluation map
of a family $F\subseteq C_b(X)$ determines the compactification
with algebra $\lan F\ran$ and the initial uniformity of $F$.
Also, an action by isometries is continuous as soon as the orbit
maps are continuous on a dense set of points (Exercise~\ref{r:simple}).

Let $\pi\colon G\times M\to M$ be a continuous isometric action
on a pointed metric space $(M,d,\0)$, fixing $\0$. By Fact~\ref{f:facts}(5), each $g\in G$
induces a linear contraction $U_g$ on $\mathcal F(M)$ such that
\[
 U_g\delta_x=\delta_{gx}\qquad(x\in M).
\]
Uniqueness gives $U_e=I$ and $U_gU_h=U_{gh}$. Since $U_{g^{-1}}$
is also a contraction, $U_g$ is a surjective linear isometry.
The orbit maps are continuous on $\delta(M)$, hence on its linear
span $\Mol(M)$. Thus the induced action on $\mathcal F(M)$ is
jointly continuous.

\begin{remark} \label{r:IsoFix}
Let $G$ act by isometries on a nonempty metric space $(M,d)$.
If $M$ is bounded, we can adjoin a $G$-fixed point $\0$ by putting
$d^+(\0,x)=c_0$ for all $x\in M$, where $c_0>0$ and
$2c_0\ge\operatorname{diam}M$ (see \cite[Proposition~2.10]{Me-cs07}).
In general, an isometric extension to $M^+:=M\cup\{\0\}$ fixing $\0$
exists if and only if some orbit is bounded, or equivalently,
every orbit is bounded. Schr\"oder \cite[Theorem~3]{Sc} proved
this criterion even for non-expansive monoid actions.
\end{remark}

Denote by $\Is(M)$ the group of all surjective isometries of $M$
fixing $\0$, with the topology of pointwise convergence.
The homomorphism $h_0\colon G\to\Is_{\mathrm{lin}}(\mathcal F(M))$,
$h_0(g)=U_g$, is strongly continuous. Taking $G=\Is(M)$ we obtain
the following.

\begin{lem} \label{l:emb}
The canonical homomorphism
\[
 h\colon\Is(M)\hookrightarrow
       (\Is_{\mathrm{lin}}(\mathcal F(M)),\mathrm{SOT}),
 \qquad h(u)\delta_x=\delta_{ux},
\]
is an embedding of topological groups.
\end{lem}
\begin{proof}
The action of $\Is(M)$ on $M$ is continuous by Exercise~\ref{r:simple},
so $h$ is continuous by the preceding argument. The equality
$\|h(u)\delta_x-h(v)\delta_x\|=d(ux,vx)$ gives injectivity
and continuity of the inverse on the image.
\end{proof}

Recall that a subgroup of $\Is_{\mathrm{lin}}(V)$ is \emph{light}
if the weak and strong operator topologies agree on it
(Definition~\ref{d:light}(3), \cite{Me-OperTop01,Me-FRepres03}).

\begin{prop} \label{t:light}
The subgroup $h(\Is(M))$ of $\Is_{\mathrm{lin}}(\mathcal F(M))$
is light. In particular, every weakly continuous homomorphism
of a topological group into this subgroup is strongly continuous.
\end{prop}
\begin{proof}
Let $h(u_i)\to h(u)$ in WOT. Then $\delta_{u_i x}\to\delta_{ux}$
weakly for every $x\in M$. By Proposition~\ref{p:w=n}(1),
$u_i x\to ux$ in $M$. Hence $h(u_i)\to h(u)$ in SOT by
Lemma~\ref{l:emb}.
\end{proof}

\begin{question} \label{q:light}\openquestionindex{q:light}{lightness of the isometry group of $\mathcal F(M)$}
For which pointed metric spaces $M$ is the full group
$\Is_{\mathrm{lin}}(\mathcal F(M))$ light?
\end{question}

\begin{remark} \label{r:light}
By Theorem~\ref{t:old}(2), $\Is_{\mathrm{lin}}(V)$ is light
whenever $V$ is reflexive. For $V=C([0,1]^2)$ this fails
(Remark~\ref{r:NotLight}). Since $\mathcal F([0,1])$ is linearly
isometric to $L_1[0,1]$, its full group of linear isometries is
not light \cite[Proposition~5.2]{AFGR}. For every weak Prague
space $M$, the group $\Is_{\mathrm{lin}}(\mathcal F(M))$ is light
\cite[Proposition~6.2 and Remark~6.3]{CDT}.
\end{remark}

\subsection{Induced dual action}

As before, let $G$ act continuously by isometries on $(M,d,\0)$,
fixing $\0$. The induced \textit{dual action} $\pi^*$ on
$\mathcal F(M)^*=\Lip_0(M)$ is given by
\[
 (gf)(v)=f(U_{g^{-1}}v),\qquad (gf)(x)=f(g^{-1}x)
 \quad (v\in\mathcal F(M),\ x\in M).
\]
It is an action by linear isometries, but need not be norm
continuous even for compact $G$ (Example~\ref{ex:NotCont}).
For an Asplund Banach space the dual action is norm continuous
by Theorem~\ref{t:dual}. However, if $M$ is infinite then
$\mathcal F(M)$ contains an isomorphic copy of $\ell_1$ \cite{CDW}
and hence is not Asplund.

\begin{fact} \label{f:DualActionGen}
Let $G$ act continuously by linear isometries on a normed space $V$.
The dual action on the weak-star compact ball $B_{V^*}$ is jointly
continuous. The same holds on every norm-bounded $G$-invariant
subset of $V^*$ with the weak-star topology.
\end{fact}
\begin{proof}
Apply Corollary~\ref{c:DualGroupAction} to the image of $G$ in
$\Is_{\mathrm{lin}}(V)$ with SOT (see also Lemma~\ref{l:opp}
and \cite[Lemma~2.4]{Me-cs07}). Now use scalar multiplication
and restriction.
\end{proof}

\begin{cor} \label{l:DualAction}
The dual action on $B_{\mathcal F(M)^*}$ and, more generally,
on every norm-bounded $G$-invariant subset of $\Lip_0(M)$
is jointly continuous for the weak-star topology, which here
coincides with the topology of pointwise convergence on $M$
by Fact~\ref{f:facts}(2).
\end{cor}

\begin{definition} \label{d:affineComp}
We use \emph{affine $G$-compactification} in the sense of
Definition~\ref{d:affinization}(2), with jointly continuous action
on the compact convex set $Q$. Thus $\a\colon X\to Q$ is a continuous
$G$-map with $\overline{\mathrm{co}}(\a(X))=Q$ (see also \cite{GM-fixp12}).
\end{definition}

In the setting of Fact~\ref{f:DualActionGen}, let $f\in V^*$
and give $Gf$ the relative weak-star topology. Put
\[
 K_f:=\overline{Gf}^{w^*},\qquad
 Q_f:=\overline{\mathrm{co}}^{w^*}(Gf)
     =\overline{\mathrm{co}}^{w^*}(K_f).
\]
Both sets are weak-star closed $G$-invariant subsets of
$\|f\|B_{V^*}$. Thus the inclusions of $Gf$ into $K_f$ and $Q_f$
give, respectively, a $G$-compactification and an affine
$G$-compactification. See Question~\ref{q:ind} and
Remark~\ref{r:amenability}.

\subsection{Induced double dual action}

The action on the bidual $\mathcal F(M)^{**}=\Lip_0(M)^*$ is
given by
\[
 (gp)(f)=p(f\circ g),\qquad (f\circ g)(x)=f(gx).
\]
In particular, $g\delta_x=\delta_{gx}$. Denote by $\U_*$ the
weak-star uniformity generated by the functions $p\mapsto p(f)$,
$f\in\Lip_0(M)$. Each translation $p\mapsto gp$ is $\U_*$-uniform,
so the bidual with its weak-star topology is a $G_{\mathrm{disc}}$-space,
where $G_{\mathrm{disc}}$ denotes the discrete copy of $G$.
Joint continuity on weak-star compact invariant subsets can fail
(Example~\ref{ex:NotCont}).
By Lemma~\ref{Teleman} applied to the right action
$fg=f\circ g$, joint continuity on the bidual unit ball is equivalent
to norm continuity of the dual action on $\Lip_0(M)$.

By Proposition~\ref{p:w=n}(2), $\delta\colon M\to(\Lip_0(M)^*,w^*)$
is a topological embedding.

\begin{remark} \label{r:APS}
The \emph{Lipschitz realcompactification} $M^{\mathcal R}$
of $(M,d)$ \cite{GarMer} can be identified with
\[
 M^{\mathcal R}=\overline{\delta(M)}^{w^*}\subseteq\mathcal F(M)^{**}.
\]
For complete $M$ see \cite[Proposition~2.3]{APS24}. The general case
follows by passing to the completion. Indeed, every real Lipschitz
function extends uniquely with the same Lipschitz constant, and the
evaluations of $M$ are norm dense among those of its completion.
\end{remark}

Since $\delta(M)$ is $G$-invariant, so is $M^{\mathcal R}$.
It is compact if and only if $d$ is bounded. Indeed,
$\|\delta_x\|=d(x,\0)$, and $p\mapsto p(d(\cdot,\0))$ extends
the function $x\mapsto d(x,\0)$ to $M^{\mathcal R}$.

The dense embedding
\[
 \d_*\colon M\hookrightarrow M^{\mathcal R}\subseteq\mathcal F(M)^{**}
\]
is a $G_{\mathrm{disc}}$-compactification for bounded $d$. In
\cite[Question~4.12]{Me-Lip25} I asked when the induced action of $G$ on
$M^{\mathcal R}$ is continuous.

Continuity can fail even for a compact group and a bounded metric
(Example~\ref{ex:NotCont}). For the case of left translations
see Proposition~\ref{p:positive}.

For bounded $d$, $\d_*$ is equivalent to the Samuel compactification
of $(M,\Unif(d))$. Indeed, $\Lip_0(M)$ is uniformly dense in
the algebra $\Unif^d(M,d,\0)$ of bounded uniformly continuous
real functions vanishing at $\0$. Adjoin the constants and apply
the proof of Fact~\ref{GRS} and Remark~\ref{r:Samuel}.

\begin{definition} \label{d:uniform}
In this chapter $\RUC_G(X)$ also allows unbounded continuous
functions. Thus $f\in\RUC_G(X)$ iff $f$ is continuous and
$\sup_{x\in X}|f(ux)-f(x)|\to0$ as $u\to e$. We write
$\RUC_G^b(X)$ for the bounded functions of Definition~\ref{d:ruc}.
\end{definition}

By Theorem~\ref{p:RUC-comp} and Corollary~\ref{Gelf}, closed unital
$G$-invariant subalgebras of $\RUC_G^b(X)$ correspond to
$G$-compactifications of $X$ (see also \cite{Vr-Embed77,Me-opit07}).
For the possible failure of properness of $\beta_G$ see
Theorem~\ref{t:notGTych}, Remarks~\ref{r:NoG-compactif}
and~\ref{r:PestSmirnov}, and \cite{Me-Ex88,Pest-Smirnov}.

Recall that an action by uniform homeomorphisms is equiuniform
iff it is bounded in the sense of Definition~\ref{d:equiun}
and Exercise~\ref{exer:Gbound}. It suffices to check boundedness
on a dense invariant subspace (Lemma~\ref{l:completion1}(1),
see also \cite[Lemma~4.5]{Me-cs07}). For the history see
Section~\ref{s:ActCompl} and \cite{Br,Vr-Embed77}.

\begin{theorem} \label{t:positive}
Let $G$ act continuously by isometries on a pointed metric
space $(M,\rho,\0)$, fixing $\0$.
\begin{enumerate}
\item If $\Lip_0(M)\subseteq\RUC_G(M)$, then the natural action
of $G$ on $M^{\mathcal R}$ is continuous.
\item If $\rho$ is bounded, then $\d_*\colon M\hookrightarrow
M^{\mathcal R}$ is a $G$-compactification if and only if
$\Lip_0(M)\subseteq\RUC_G(M)$.
\end{enumerate}
\end{theorem}
\begin{proof}
(1) Identify $M$ with $\delta(M)$ as in Remark~\ref{r:APS}.
Since $\Lip_0(M)$ generates $\U_*|_M$, our assumption means
that the action on $M$ is $\U_*|_M$-bounded. Each translation
on $M^{\mathcal R}$ is $\U_*$-uniform, so the action on the
dense subspace $M$ is equiuniform. Apply Lemma~\ref{l:completion1}(1).

(2) Sufficiency follows from (1) and compactness of $M^{\mathcal R}$.
Conversely, by Lemma~\ref{f-c=r}, every continuous function on
the compact $G$-space $M^{\mathcal R}$ is RUC. Apply this to
$p\mapsto p(f)$ for $f\in\Lip_0(M)$ and restrict to $\delta(M)$.
\end{proof}

\begin{cor} \label{c:TildeCont}
Let $\pi\colon G\times M\to M$ be a continuous isometric action
on $(M,\rho,\0)$, fixing $\0$. Suppose that $\rho$ satisfies
condition~(B) of
Section~\ref{s:ActCompl}, i.e.,
\[
 \forall\eps>0\ \exists U\in N_e\quad
 \rho(ux,x)<\eps\qquad (u\in U,\ x\in M).
\]
Then the induced action $\widetilde{\pi}\colon G\times
M^{\mathcal R}\to M^{\mathcal R}$ is continuous.
\end{cor}
\begin{proof}
Apply Theorem~\ref{t:positive}(1), using
$|f(ux)-f(x)|\le\|f\|_{\Lip}\,\rho(ux,x)$.
\end{proof}

\begin{prop} \label{p:positive}
Let $G$ be a metrizable topological group with a bounded compatible
left-invariant metric $\rho$. Adjoin to $G$ an equidistant point
$\0$ fixed by all left translations, as in Remark~\ref{r:IsoFix}.
For $M=G\cup\{\0\}$ the embedding $\d_*\colon M\hookrightarrow
M^{\mathcal R}$ is a $G$-compactification iff $G$ is SIN.
\end{prop}
\begin{proof}
Since $G$ is metrizable and $M$ is bounded, Lupini's criterion
\cite[Theorem~8.3]{Lupini-Lip} gives joint continuity iff
\[
 \sup_{x\in G}\rho(ux,x)=\sup_{x\in G}\rho(x^{-1}ux,e)
 \longrightarrow 0\qquad (u\to e).
\]
This says precisely that every neighborhood of $e$ contains
all conjugates of some neighborhood of $e$.
\end{proof}

\begin{example} \label{ex:NotCont}
Let $M=(\R^2,\rho,\0)$, where $\rho(x,y)=\min\{\|x-y\|,1\}$
and $\0=(0,0)$. Let the compact group $G=\T$ act on $M$ by
rotations about $\0$.
\begin{enumerate}
\item The map $\d_*\colon M\hookrightarrow M^{\mathcal R}$ is
a $G_{\mathrm{disc}}$-compactification but fails to be a
$G$-compactification.
\item For $A=\Z\times\{0\}$ and $f_A(x)=\rho(A,x)$ the orbit
map $g\mapsto gf_A$ from $\T$ to $\Lip_0(M)$ fails to be
norm continuous.
\end{enumerate}
\end{example}
\begin{proof}
Clearly $f_A\in\Lip_0(M)$. Put $x_n=(n,0)$ and let $g_n$ be
rotation through $\arcsin(1/n)$. Then $g_n\to e$ and
$f_A(x_n)=0$. Since the second coordinate of $g_n^{-1}x_n$
is $-1$, we have $f_A(g_n^{-1}x_n)=1$. Thus
$f_A\notin\RUC_G(M)$, proving (1) by Theorem~\ref{t:positive}(2).
Since $\rho(x_n,\0)=1$ and $(g_nf_A-f_A)(\0)=0$, we also have
$\|g_nf_A-f_A\|_{\Lip}\ge1$, proving (2).
\end{proof}

\subsection*{Equivariant Gromov compactifications}

\begin{definition} \label{d:GromCom}
Let $G$ act continuously by isometries on a bounded metric space
$(X,d)$. As in Section~\ref{s:Grom}, the \emph{Gromov compactification}
$\g\colon X\to\g X$ is generated by the distance functions
$\g_a(x)=d(a,x)$, $a\in X$. It is a proper $G$-compactification
by Theorem~\ref{t:Gr-comp}(1) (see also \cite{Me-opit07,IbMe20,Pest-Smirnov}).
\end{definition}

For a separable metric space $(M,d)$, Garling's space of
\emph{metric types}~\cite{Garling} is precisely
$T(M)=\overline{\mathcal T(M)}^{\,p}$ of Section~\ref{s:Grom},
where $\mathcal T(x)=d(x,\cdot)$. It is locally compact and
$\sigma$-compact by Proposition~\ref{p:typ}.

\begin{prop} \label{p:Garling}
Let $G$ act continuously by isometries on a separable metric
space $(M,d)$. There is a unique continuous action
$\pi_T\colon G\times T(M)\to T(M)$ extending the given action
via $\mathcal T$. If $d$ is bounded, $\mathcal T$ is equivalent
to the Gromov $G$-compactification of $M$.
\end{prop}
\begin{proof}
Apply Proposition~\ref{p:typ} and use density for uniqueness.
For bounded $d$ the distance functions generate both compactifications.
\end{proof}

\section{Representations of \texorpdfstring{$G$}{G}-spaces on Lipschitz-free spaces} \label{s:Repr}

\begin{definition} \label{d:RepresFL}
Let $X$ be a $G$-space and $(M,d,\0)$ a pointed metric space.
A \textit{representation} of $(G,X)$ on the Lipschitz-free space
$\mathcal F(M)$ is a pair $(h,\a)$, where $h\colon G\to\Is(M)$
is a continuous homomorphism and $\a\colon X\to\mathcal F(M)^*$
is a bounded weak-star continuous $G$-map.
The representation is \textit{proper} if $\a$ is a topological embedding.
\end{definition}

By Lemma~\ref{l:emb}, $h$ induces a strongly continuous homomorphism
$g\mapsto U_g$ into $\Is_{\mathrm{lin}}(\mathcal F(M))$, where
$U_g\delta_v=\delta_{h(g)v}$. Thus $(U,\a)$ is a representation
in the sense of Definition~\ref{d:reprG}. Writing $gv=h(g)v$,
we have $(gf)(v)=f(g^{-1}v)$ for $f\in\Lip_0(M)$.
On bounded invariant sets the dual action is jointly continuous
for the weak-star topology by Corollary~\ref{l:DualAction}.

\begin{question} \label{q:REPR}\openquestionindex{q:REPR}{representations on prescribed classes of Lipschitz-free spaces}
Given a class $\mathcal K$ of pointed metric spaces, which $G$-spaces
$X$ admit a proper representation on $\mathcal F(M)$ for some
$M\in\mathcal K$ in the sense of Definition~\ref{d:RepresFL}?
\end{question}

\begin{thm} \label{t:suff}
Every compact $G$-space $K$ admits a proper representation on
$\mathcal F(M)$, where $M=B_{C(K)}$ with the supremum metric
and the distinguished point $\0$.
\end{thm}
\begin{proof}
By Lemma~\ref{f-c=r}, $(gv)(x)=v(g^{-1}x)$ defines a continuous
linear isometric action on $C(K)$. Restrict it to $M$.
For $a\in K$ put $p_a(v)=v(a)$, $v\in M$.
Then $p_a\in B_{\Lip_0(M)}$ and
$(gp_a)(v)=p_a(g^{-1}v)=v(ga)=p_{ga}(v)$.
By Fact~\ref{f:facts}(2), the map
$p\colon K\to B_{\mathcal F(M)^*}$, $a\mapsto p_a$, is weak-star
continuous. Since $M$ separates points of $K$ and $K$ is compact,
$p$ is a topological embedding.
\end{proof}

The construction is functorial. For every non-expansive $G$-map
$u\colon M_1\to M_2$ preserving the base point, the adjoint of
its linearization $\mathcal F(u)=\bar u$ (Fact~\ref{f:facts}(5))
induces a weak-star continuous affine $G$-map
\[
 \mathcal F(u)^*\colon B_{\Lip_0(M_2)}\to B_{\Lip_0(M_1)},
 \qquad F\mapsto F\circ u.
\]
A factor map $q\colon K_1\to K_2$ of $G$-flows induces an isometric
$G$-embedding $u\colon B_{C(K_2)}\to B_{C(K_1)}$, $v\mapsto v\circ q$.
Then $\mathcal F(u)^*p_a=p_{q(a)}$ for every $a\in K_1$.

\begin{cor} \label{c:suff}
A $G$-space $X$ is $G$-compactifiable iff it admits a proper
representation as in Definition~\ref{d:RepresFL} on some
$\mathcal F(M)$. Moreover, $M$ can be chosen bounded.
\end{cor}
\begin{proof}
For a proper $G$-compactification $X\hookrightarrow K$ restrict
the representation of Theorem~\ref{t:suff} to $X$. Conversely,
apply Lemma~\ref{l:repr}.
\end{proof}

For compact $X$ in Question~\ref{q:REPR}, $M$ can be chosen
separable iff $X$ is metrizable, and boundedly compact iff $X$ is
metrizable and the action is equicontinuous
(Lupini \cite[Proposition~9.1 and Theorem~9.3]{Lupini-Lip}).

\begin{lem} \label{l:PK-embedding}
Let $K$ be a compact Hausdorff space and $M=B_{C(K)}$ as above.
Then
\[
 j\colon C(K)^*\to\Lip_0(M),\qquad j(\mu)(v)=\mu(v)
\]
has the following properties.
\begin{enumerate}
\item $j$ is a linear isometric embedding.
\item Its restriction to $B_{C(K)^*}$ is an affine topological
embedding into $B_{\Lip_0(M)}$ for the respective weak-star topologies.
\end{enumerate}
\end{lem}
\begin{proof}
By Fact~\ref{f:facts}(4), the inclusion $M\hookrightarrow C(K)$
induces a linear contraction $T\colon\mathcal F(M)\to C(K)$,
$T\delta_v=v$. Since $\|\delta_v\|=\|v\|\le 1$ for $v\in M$,
$T(B_{\mathcal F(M)})=B_{C(K)}$. Hence $j=T^*$ is a weak-star
continuous linear isometry. The second assertion follows by compactness.
\end{proof}

\begin{remark} \label{r:P(K)}
In Theorem~\ref{t:suff}, $TU_g\delta_v=gv=gT\delta_v$, so $T$
and $j$ are $G$-maps. Since $p_a=j(\delta_a)$, we obtain by
Lemma~\ref{l:PK-embedding} and Lemma~\ref{l:state}(2)
\[
 \overline{\mathrm{co}}^{w^*}p(K)=j(P(K)).
\]
Thus the weak-star closed convex hull of $p(K)$ is affinely
$G$-isomorphic to $P(K)$. Compare Example~\ref{e:measures}.
\end{remark}

\begin{definition} \label{d:affCOMP}
Let $(h,\a)$ be a representation of $(G,X)$ on a Banach space $V$
as in Definition~\ref{d:reprG}.
\begin{enumerate}
\item We call $(h,\a)$ \emph{amenable} if the induced affine
$G$-compactification $Q_\a:=\overline{\mathrm{co}}^{w^*}(\a(X))$
contains a $G$-fixed point (Definition~\ref{d:affineComp}).
\item For the given $h$, we call $f\in V^*$ \emph{amenable} if
$Q_f:=\overline{\mathrm{co}}^{w^*}(Gf)$ contains a $G$-fixed point.
Equivalently, the tautological representation of $Gf$ on $V$
is amenable, where $Gf$ carries the relative weak-star topology.
\end{enumerate}
\end{definition}

For a nonempty $G$-flow $K$ the canonical representation on $C(K)$
(Remark~\ref{r:Tel}) is amenable iff $K$ admits an invariant
probability measure. The same holds for the representation of
Theorem~\ref{t:suff}. Indeed, the corresponding affine $G$-flows
are $P(K)$ and $j(P(K))$, respectively, by Remark~\ref{r:P(K)}.

Let $G$ act continuously by isometries on $(M,d,\0)$, fixing $\0$.
For $f\in\Lip_0(M)$ we use the notation introduced after
Definition~\ref{d:affineComp}, writing
\[
 K_f=\overline{Gf}^{w^*},\qquad
 Q_f=\overline{\mathrm{co}}^{w^*}(K_f).
\]
If $M$ is separable then $\mathcal F(M)$ is separable and $K_f$
is metrizable. For the classes of systems and functions in the next
two questions see Remark~\ref{r:univ}(3) and Lemma~\ref{l:ourclasses}.

\begin{question} \label{q:ind}\openquestionindex{q:ind}{the flows $K_f$ and fixed points in $Q_f$}
Let $f\in\Lip_0(M)$.
\begin{itemize}
\item[(a)] When is $K_f$ WAP, HNS or tame?
Equivalently, if $K_f$ is metrizable, when does it admit a proper
representation on a reflexive, Asplund or Rosenthal space,
respectively (Theorem~\ref{t:Bomba}(2))?
\item[(b)] When does $Q_f$ contain a $G$-fixed point?
\end{itemize}
\end{question}

\begin{fact} \label{f:measure} \cite[Proposition~2.2]{GM-fixp12}
Every nonempty compact HNS $G$-system $K$ admits an invariant
probability measure. Hence every affine $G$-compactification of $K$
contains a $G$-fixed point and every Banach representation of
$(G,K)$ is amenable.
\end{fact}
\begin{proof}
Apply Proposition~\ref{inv-m} and the barycenter map of
Proposition~\ref{bar}(2)(a).
\end{proof}

If $K_f$ is WAP, HNS or tame, so is $Q_f$. Indeed, for
$a\in C(K_f)$ put $\widehat a(\mu)=\mu(a)$ on $P(K_f)$.
The map $a\mapsto\widehat a$ is an equivariant linear isometry,
so it preserves relative weak compactness of orbits. For HNS and
tame systems apply Proposition~\ref{p:from X to B*} to $aG$ and
restrict to $P(K_f)$. Thus $\widehat a$ is WAP, Asplund or tame,
respectively. These functions separate measures, so the closed
algebra property and the Stone--Weierstrass theorem give the
assertion for $P(K_f)$. Now $Q_f$ is a $G$-factor of $P(K_f)$ by
Proposition~\ref{bar}(2)(a). Use isometric pullback for WAP and
Lemmas~\ref{l:HNS-prop}(1) and~\ref{l:both}(1) for HNS and tame
systems, respectively.

In particular, if $K_f$ is HNS then every $\varphi\in Q_f$ is
amenable. Indeed, $K_\varphi\subseteq Q_f$ is HNS, so
Fact~\ref{f:measure} applied to $K_\varphi$ gives a fixed point
in $Q_\varphi$.

This applies also when $K_f$ is norm separable. The norm
uniformity has a base of weak-star closed entourages, so $K_f$
is weak-star to norm fragmented by Lemma~\ref{l:unif-lind-fr}.
Since $G$ acts by norm isometries, $K_f$ is HNS.
For a related fixed point theorem for norm separable weak-star
compact convex sets see \cite[Theorem~1.2]{Gl-YomDin}.

For $f\in\Lip_0(M)$ and $v\in M$ consider the matrix coefficient
\[
 mat_{f,v}(g):=f(g^{-1}v)=(gf)(v).
\]
This is $m_{\delta_v,f}$ for the co-representation
$g\mapsto U_{g^{-1}}$ (Definition~\ref{d:mat}). In particular,
$mat_{f,v}\in\RUC(G)$ by Lemma~\ref{introversion}(3).

\begin{question} \label{q:WAP}\openquestionindex{q:WAP}{WAP, Asplund and tame coefficients $mat_{f,v}$}
Under which conditions on $f$ and $v$ does $mat_{f,v}$ belong to
$\WAP(G)$, $\Asp(G)$ or $\Tame(G)$?
\end{question}

For instance, take the internal metric functional
$f=\mu_a$ of Section~\ref{s:horo}. Then $K_{\mu_a}$ is a subflow
of the metric compactification and
$mat_{\mu_a,v}(g)=d(ga,v)-d(a,\0)$.
For bounded stable metrics both $K_{\mu_a}$ and $mat_{\mu_a,v}$
are WAP by Theorem~\ref{t:WAP}. For complete finite-rank median
metric spaces both are tame by Corollary~\ref{c:med-metric},
since the coefficient is obtained by evaluating at $v$ along
the orbit of $\mu_a$.

\begin{exer}\label{ex:cyclic-Lip}
In Questions~\ref{q:ind}(a) and~\ref{q:WAP} fix $f\in\Lip_0(M)$.
Show that $K_f$ is WAP (respectively, HNS or tame) iff
$mat_{f,v}\in\WAP(G)$ (respectively, $\Asp(G)$ or $\Tame(G)$)
for every $v\in M$. It suffices to take $v$ in a dense subset of $M$.
\end{exer}

\begin{remark} \label{r:functorial}
Let $K$ be a $G$-flow with a dense orbit $Gx_0$.
In Theorem~\ref{t:suff} take $f=p_{x_0}\in\Lip_0(M)$.
By equivariance of $p$ and Remark~\ref{r:P(K)},
\[
 K_f=p(K),\qquad Q_f=j(P(K)),\qquad mat_{f,v}(g)=v(gx_0).
\]
\end{remark}

\begin{prop} \label{p:MeGl}
The discrete free group $G=F_2$ admits an isometric action on a
bounded separable pointed metric space $M$, fixing $\0$, such that
for some $f\in\Lip_0(M)$ the $G$-flow $K_f$ is tame and minimal
and $Q_f$ has no $G$-fixed point. Thus the tautological representation
of $(G,K_f)$ on $\mathcal F(M)$ is not amenable.
\end{prop}
\begin{proof}
Take the system $(H,K)$ of Example~\ref{ex:NoFixed}(1).
In \cite[Example~3.1]{GM-fixp12} the group $H$ has two generators.
Pull the action back along an epimorphism $F_2\to H$.
The family of transformations is unchanged, so minimality,
tameness and the absence of an invariant probability measure persist.
Put $M=B_{C(K)}$, which is separable since $K$ is compact metrizable.
For $x\in K$ put $f=p_x$. By minimality and Remark~\ref{r:functorial},
$K_f=p(K)$ and $Q_f=j(P(K))$. Hence $Q_f$ has no $G$-fixed point.
\end{proof}

\begin{remark} \label{r:projective-coeff}
Concerning Question~\ref{q:WAP}, consider the action of $G=F_2$ on
$K=\mathbb P^1(\R)$ obtained in Proposition~\ref{p:MeGl} from the
example \cite[Example~3.1]{GM-fixp12}.
Put $M=B_{C(K)}$, $x_0=[1:0]$ and take
\[
 f=p_{x_0}\in\Lip_0(M),\qquad v([x:y])=\frac{x^2}{x^2+y^2}.
\]
Then $v\in M$ and the matrix coefficient $m:=mat_{f,v}$ belongs
to $\Tame(G)\setminus\Asp(G)$.

Indeed, $m(g)=v(gx_0)$ by Remark~\ref{r:functorial}. Hence the
continuous $G$-map $\Phi\colon K\to[0,1]^G$,
$\Phi(z)(t)=v(tz)$, sends $x_0$ to $m$. Since $Gx_0$ is dense
in $K$, we have $\Phi(K)=X_m$, the cyclic system of $m$
(Lemma~\ref{l:prop}(3)).
To see that $\Phi$ is injective, write
$z=[\cos\theta:\sin\theta]$ with $\theta$ taken modulo $\pi$.
Some $r\in G$ acts by a rotation through an angle $\alpha$ with
$\alpha/\pi$ irrational. Hence $v(z)=\cos^2\theta$ and
$v(rz)=\cos^2(\theta+\alpha)$ determine both $\cos 2\theta$ and
$\sin 2\theta$, since $\sin 2\alpha\ne 0$.
Thus $X_m$ is $G$-isomorphic to $K$. It is tame and admits no
invariant probability measure, so it cannot be HNS by
Fact~\ref{f:measure}. Now apply Lemma~\ref{l:classes}(1).
\end{remark}

\section{Equivariant metric (horo) compactifications}
\label{s:horo}

There are several versions of the metric compactification,
one of them due to Gromov \cite{Gro81}. We use the topology of
pointwise convergence (see \cite{Gut,GutDiss,Daniil} and
\cite[Remark~2.6]{Duchesne}).
For a pointed metric space $(M,d,\0)$ put
\[
 \mu\colon M\to\R^M,\qquad a\mapsto\mu_a,\qquad
 \mu_a(x):=d(a,x)-d(a,\0).
\]
We call $\mu_a$ an \emph{internal metric functional}.
The pointwise closure $\widetilde M$ of $\mu(M)$ is compact,
since $|\mu_a(x)|\le d(x,\0)$. The map
$\mu\colon M\to\widetilde M$ is the \emph{metric compactification}
(\emph{horocompactification}, \emph{Busemann compactification}) of $M$.
Its remainder $\partial(\widetilde M):=\widetilde M\setminus\mu(M)$
is the \emph{horofunction boundary}. Changing the base point to $b$
gives an equivalent compactification via $u\mapsto u-u(b)$, with
inverse $v\mapsto v-v(\0)$.

\begin{remark} \label{r:NotEmb}
The map $\mu$ is continuous and injective
(Theorem~\ref{t:hori}) but need not be a topological embedding.
Indeed, for $M=\ell_1$, $x\in M$ and $t\ge0$ we have
\[
 |\mu_{te_n}(x)-\mu_{\0}(x)|
 =\bigl||t-x_n|-t-|x_n|\bigr|\le 2|x_n|.
\]
Thus $\mu_{ne_n}\to\mu_{\0}$ pointwise, although $\|ne_n\|_1\to\infty$
(see \cite[p.~25]{GutDiss} and \cite[Remark~1.5]{Daniil}).
As M.I.~Garrido pointed out to us, even the bounded subspace
$\{\0\}\cup\{e_n:n\in\N\}$ of $\ell_1$ gives such an example.
Indeed, take $t=1$.
\end{remark}

For every proper geodesic metric space $M$ the map $\mu$ is a
topological embedding. Here proper means that all closed balls are
compact. For a general criterion see \cite[Theorem~2.1]{Daniil}.

\begin{definition} \label{d:equidistant}
A point $x_0\in M$ is \emph{equidistant} (or \emph{$c_0$-equidistant})
if $d(x,x_0)=c_0>0$ for every $x\in M\setminus\{x_0\}$.
\end{definition}

In this case $\operatorname{diam}M\le 2c_0$. Conversely, given a
bounded metric $G$-space $X$ with an isometric action, choose $c_0>0$
with $2c_0\ge\operatorname{diam}X$ and adjoin a $c_0$-equidistant
$G$-fixed point $\0$ (Remark~\ref{r:IsoFix}). Theorem~\ref{t:hori}(2)
relates the metric compactification of $M=X\cup\{\0\}$ to the
Gromov compactification of the original space $X$.

\begin{theorem} \label{t:hori}
Let $G$ act continuously by isometries on $(M,d,\0)$, fixing $\0$,
and let $h\colon G\to\Is(M)$ be the corresponding homomorphism.
\begin{enumerate}
\item
\begin{enumerate}
\item The pair $(h,\mu)$ is a representation of the $G$-space $M$
on $\mathcal F(M)$ in the sense of Definition~\ref{d:RepresFL}.
The map $\mu$ is injective and, if $M\ne\{\0\}$,
$\|\mu_a\|_{\Lip}=1$ for every $a\in M$.
\item The induced $G$-compactification
$\mu\colon M\to\overline{\mu(M)}^{w^*}\subseteq B_{\mathcal F(M)^*}$
coincides with the metric compactification of $M$.
\end{enumerate}
\item Suppose that $\0$ is $c_0$-equidistant and
$X:=M\setminus\{\0\}$ is nonempty.
\begin{enumerate}
\item The restriction $\mu|_X\colon X\to\overline{\mu(X)}^{w^*}$
is a proper $G$-compactification equivalent to the Gromov
compactification of $X$ (Definition~\ref{d:GromCom}).
\item If $\operatorname{diam}X<2c_0$, then $\mu$ is a
topological embedding of $M$.
\end{enumerate}
\end{enumerate}
\end{theorem}
\begin{proof}
(1) Each $\mu_a$ belongs to $B_{\Lip_0(M)}$ and
$\mu_a(x)-\mu_a(a)=d(a,x)$. This gives the norm assertion and
also injectivity, since
$(\mu_a-\mu_b)(b)-(\mu_a-\mu_b)(a)=2d(a,b)$.
Put
\begin{equation} \label{eq:1}
 \varPhi:=\{\varphi_x:x\in M\},\qquad
 \varphi_x(a):=\mu_a(x)=d(a,x)-d(a,\0).
\end{equation}
Each $\varphi_x$ is bounded and $2$-Lipschitz.
By Fact~\ref{f:facts}(1),(2) the weak-star compact dual ball
$B_{\mathcal F(M)^*}=B_{\Lip_0(M)}$ carries the pointwise topology.
Hence $\mu$ is weak-star continuous and the two closures agree.
The topology induced on $M$ by $\mu$ is the initial topology
of $\varPhi$ (see the proof of Fact~\ref{GRS}).

Since $g\0=\0$, we have $\mu_{ga}(x)=\mu_a(g^{-1}x)=(g\mu_a)(x)$.
By Lemma~\ref{l:emb}, $U_g\delta_x=\delta_{gx}$ defines a strongly
continuous representation on $\mathcal F(M)$. The dual action on
the ball is jointly continuous by Corollary~\ref{l:DualAction}
(see also \cite[Lemma~2.5]{Duchesne}).

(2) On $X$ we have $\varphi_x=\g_x-c_0$ for $x\in X$ and
$\varphi_{\0}=0$. Thus $u\mapsto u|_X+c_0$ identifies
$\overline{\mu(X)}^{w^*}$ with the pointwise closure of
$\{\g_x:x\in X\}$. The inverse subtracts $c_0$ and adjoins the
zero coordinate at $\0$. Now apply Theorem~\ref{t:Gr-comp}(1)
and \cite[Proposition~2.3]{IbMe20}.
If $\operatorname{diam}X<2c_0$, then for any $y\in X$,
\[
 \sup_{x\in X}\varphi_y(x)\le\operatorname{diam}X-c_0
 <c_0=\varphi_y(\0).
\]
Thus $\mu_{\0}$ is isolated in $\mu(M)$, proving (2b).
\end{proof}

\begin{remark} \label{r:link}
The map $\mu$ extends to a continuous map
$q\colon M^{\mathcal R}\to\widetilde M$ with dense image.
Indeed, $\psi_x:=\varphi_x-d(x,\0)\in\Lip_0(M)$ by \eqref{eq:1}.
By Remark~\ref{r:APS} we may put
\[
 q(p)(x)=p(\psi_x)+d(x,\0)\qquad(p\in M^{\mathcal R}).
\]
Then $q(\delta_a)=\mu_a$. For a continuous isometric action of $G$
fixing $\0$, the map $q$ is equivariant by density.
If $M$ is bounded, then $M^{\mathcal R}$ is compact and $q$ is onto.
If, in addition, $\Lip_0(M)\subseteq\RUC_G(M)$, then $q$ is a factor
map of $G$-compactifications by Theorem~\ref{t:positive}(2).

For every metric space $M$ its metric compactification
$\widetilde M$ is a factor of the Gromov compactification $\g M$
(Definition~\ref{d:Gr-comp}). Indeed, each $\varphi_x$ is bounded
and uniformly continuous with respect to $\U_{w,d}$, hence extends
to the corresponding Samuel compactification. These extensions
give a continuous map $\g M\to\widetilde M$ which is onto by
compactness and equivariant by density.
\end{remark}

Recall that a metric $d$ is \emph{stable} if
$d\colon M\times M\to\R$ has the DLP
(Section~\ref{s:Groth-DLP} and Remark~\ref{r:stable-Gr}, see also \cite{Garling}).
For the DLP criterion of weak almost periodicity see
Fact~\ref{f:GrothDLP}(1) and Definition~\ref{d:WAP}(1).
The following argument allows us to omit the separability
assumption in \cite[Theorem~6.5(2)]{Me-Lip25}.

\begin{theorem} \label{t:WAP}
Let $G$ act continuously by isometries on $(M,d,\0)$, fixing $\0$.
Suppose that $d$ is bounded and stable. Then
\begin{enumerate}
\item The metric $G$-compactification $\widetilde M$ is a WAP $G$-flow.
\item The $G$-flows $\widetilde M$ and $K_{\mu_a}$, $a\in M$, admit
proper strongly continuous representations on a reflexive Banach
space. Every $\mu_a$ is amenable.
\item $mat_{\mu_a,v}\in\WAP(G)$ for all $a,v\in M$.
\end{enumerate}
\end{theorem}
\begin{proof}
(1),(2) Put $K=\widetilde M$. For each $z\in M$ consider the evaluation
\begin{equation} \label{eq:GromovNewPar}
 E_z\colon K\to\R,\qquad E_z(u)=u(z),\qquad E_z\circ\mu=\varphi_z.
\end{equation}
The family $\{E_z:z\in M\}$ separates points, is uniformly bounded
by $\operatorname{diam}M$ and is $G$-invariant since $gE_z=E_{gz}$.
By stability and Fact~\ref{f:GrothDLP}(1), the family
$\{d(\cdot,z):z\in M\}$ is relatively weakly compact in $C_b(M)$.
Subtracting $d(\cdot,\0)$ gives the same conclusion for $\varPhi$.
Since pullback by $\mu$ is a linear isometry of $C(K)$ into $C_b(M)$,
the evaluations form a relatively weakly compact family in $C(K)$.

Thus this family has the DLP on $K$. By Theorem~\ref{t:WRN}(3)
we obtain a proper strongly continuous reflexive representation
of $K$, which restricts to each $K_{\mu_a}$. In particular, $K$
is WAP by Theorem~\ref{t:Bomba}(1). Each $K_{\mu_a}$ is therefore
HNS by Lemma~\ref{l:ourclasses}, so $\mu_a$ is amenable by
Fact~\ref{f:measure}.

(3) The function $mat_{\mu_a,v}(g)=E_v(g\mu_a)$ is the pullback
of the WAP function $E_v$ under the orbit map $g\mapsto g\mu_a$.
\end{proof}

A Banach space $V$ is \emph{stable} if its norm metric is stable
\cite{KMa,Garling}. Examples are the spaces $L_p(\lambda)$,
$1\le p<\infty$.

\begin{cor} \label{c:StableBanach}
Let $V$ be a stable Banach space and $G=\Is_{\mathrm{lin}}(V)$
with the strong operator topology. For the natural action of $G$
on the closed unit ball $B_V$ with base point $\0$, the metric
compactification $\widetilde{B_V}$ is WAP and every internal
metric functional $\mu_a$, $a\in B_V$, is amenable.
\end{cor}

\begin{question} \label{q:tame}\openquestionindex{q:tame}{HNS and tame metric compactifications}
For which continuous isometric actions of $G$ on $M$ is the metric
compactification $\widetilde M$ hereditarily non-sensitive (HNS),
or at least tame? For which Banach spaces $V$ does this hold
for $M=B_V$ and $G=\Is_{\mathrm{lin}}(V)$?
\end{question}

Let $G$ act continuously by isometries on a bounded metric space
$M$, fixing $\0$. Then $\g M$ is HNS (respectively, tame or WAP)
iff $\widetilde M$ is. Indeed, $\widetilde M$ is a factor of $\g M$
by Remark~\ref{r:link}. Conversely, identifying $\g M$ with the
pointwise closure of $\{d(a,\cdot):a\in M\}$, we see that
\[
 t\mapsto(t-t(\0),t(\0))
\]
embeds $\g M$ equivariantly into
$\widetilde M\times[0,\operatorname{diam}M]$ with trivial action
on the interval. Use Lemmas~\ref{l:HNS-prop}(1) and~\ref{l:both}(1).
For WAP use isometric pullback for factors and the closed algebra
property for products and closed subsystems.

For a complete locally convex median space with compact intervals,
Fioravanti \cite[Proposition~4.21]{Fioravanti} identified the
Roller compactification with the metric compactification.
For continuous isometric actions on complete finite-rank median
metric spaces, Corollary~\ref{c:med-metric} gives tameness and
even a Rosenthal representation. No fixed point in $M$ is needed.

\begin{ex} \label{ex:horo-coordinates}
For $M=B_{c_0}$ the metric compactification $\widetilde M$
is nontame even under the action of the group of coordinate
permutations. Indeed, for every nonempty finite $F\subset\N$ put
$a_F=-\sum_{j\in F}e_j$. Then $\mu_{a_F}(e_i)=\ch_F(i)$.
This realizes every prescribed pattern of zeros and ones on
finitely many indices. Thus the translates $E_{e_i}$ of $E_{e_1}$
form an independent
sequence. Apply Theorem~\ref{t:tame-f} and compare the proof of
Theorem~\ref{t:g1}(1).

More generally, for $M=B_{c_0(\Gamma)}$ and
$G\le\Is_{\mathrm{lin}}(c_0(\Gamma))$, the metric compactification
$\widetilde M$ is a tame $G$-flow
iff every $G$-orbit in $\Gamma$ is finite. Indeed, the isometries
are signed permutations, since their adjoints permute the extreme
points $\pm e_i^*$ of $B_{\ell_1(\Gamma)}$. An infinite orbit
gives translates $E_{\sigma_n e_{i_n}}$ of a single evaluation,
with distinct $i_n$ and $\sigma_n\in\{-1,1\}$. Use
$a_F=-\sum_{n\in F}\sigma_n e_{i_n}$ as above.
Conversely, if all the orbits in $\Gamma$ are finite, every finitely
supported vector has finite orbit. Hence every orbit in $M$ is
totally bounded. Since $\|E_x-E_y\|_\infty\le d(x,y)$, the
evaluations are almost periodic and separate points. Thus the
flow is even equicontinuous.

For the action by coordinate permutations on all of $\ell_1$ take
$a_F=\sum_{j\in F}e_j$. Then $\mu_{a_F}(e_i)=1-2\ch_F(i)$,
again giving an independent sequence. Thus boundedness cannot
be omitted in Theorem~\ref{t:WAP}(1), even for a stable Banach space.
\end{ex}

\begin{remark} \label{r:DouchaK}
Question~\ref{q:tame} makes sense also for actions which need not
fix the base point (Remark~\ref{r:nonpointed}).
For example, let $T$ be a surjective isometry of a metric space
with a weak conical bicombing. By Karlsson \cite[Theorem~1]{Karlsson},
$T$ fixes a point of $\widetilde M$. If $T$ has no fixed point
in $M$, this point belongs to $\partial(\widetilde M)$ by
equivariance and injectivity of $\mu$. We thank M.~Doucha for
drawing our attention to this work.
\end{remark}

\begin{remark} \label{r:amenability}
By Day's theorem, $G$ is amenable iff every nonempty $G$-flow
admits an invariant probability measure. It suffices to test
$\beta_G G$ by universality (see \cite[Theorem~III.3.1]{Gl-book}
and \cite[Theorem~G.1.7]{BHV}).
\end{remark}

\begin{remark} \label{r:affine} (\emph{Affine horocompactification})
Let $G$ act continuously by isometries on $(M,d,\0)$, fixing $\0$.
Put
\[
 C:=\widetilde M^{\mathrm{aff}}
   =\overline{\mathrm{co}}^{w^*}(\widetilde M)
   =\overline{\mathrm{co}}^{w^*}(\mu(M)).
\]
This weak-star closed convex hull lies in $B_{\mathcal F(M)^*}$.
By Corollary~\ref{l:DualAction} and Definition~\ref{d:affineComp},
$(\mu,C)$ is an affine $G$-compactification of $M$.
We call it the \emph{affine horocompactification} and
$C\setminus\mu(M)$ the \emph{affine horofunction boundary}.
\end{remark}

\begin{question} \label{q:MetrAmen}\openquestionindex{q:MetrAmen}{fixed points and amenable functionals in $C\setminus\mu(M)$}
What is the role of the functions $f\in C\setminus\widetilde M$
and of the extreme points of $C$ in the theory of horocompactifications?
We call the action on $M$ \emph{metrically amenable} if
$C\setminus\mu(M)$ contains a $G$-fixed point. When does this
happen? Does it suffice that $M\ne\{\0\}$ and $\mu$ be an embedding
(cf.~\cite[Remark~10.5 and \S11(3)]{Lupini-Lip})?

Which $f\in C\setminus\mu(M)$ are amenable in the sense of
Definition~\ref{d:affCOMP}(2)?
\end{question}

\emph{Extreme points.} We always have
$\mu(M)\subseteq\operatorname{ext} C\subseteq\widetilde M$.
Indeed, $\mu_a(x)-\mu_a(a)=d(a,x)$ for every $x\in M$.
In a midpoint decomposition of $\mu_a$ in $B_{\Lip_0(M)}$ both
functions must attain all these equalities. Since they vanish
at $\0$, both coincide with $\mu_a$. The second inclusion follows
from Milman's theorem.

For $M=B_{\ell_1(\Gamma)}$ this gives
$\operatorname{ext} C=\widetilde M=\mu(M)$, answering the question
in \cite[\S11(3)]{Lupini-Lip}. Indeed, $M$ is compact for coordinatewise
convergence by the finite partial sum inequalities. For fixed $x\in M$
the series
\[
 \mu_a(x)=\sum_{\gamma\in\Gamma}
 \bigl(|a_\gamma-x_\gamma|-|a_\gamma|\bigr)
\]
converges uniformly in $a$, since the summands are bounded in modulus
by $|x_\gamma|$. Hence $\mu$ is continuous for this topology and
$\mu(M)$ is compact.

\emph{Amenable functionals.} If $\widetilde M$ is HNS, every $f\in C$
is amenable. Indeed, the argument after Fact~\ref{f:measure} applied
to $\widetilde M$ in place of $K_f$ shows that $C$ is HNS.
Now apply Fact~\ref{f:measure} to $K_f\subseteq C$ to obtain
a fixed point in $Q_f$. However, $\mu_{\0}$ may be the only fixed
point of $C$, even for bounded stable metrics
\cite[Corollary~10.3]{Lupini-Lip}.

\begin{prop} \label{p:horo-fixed}
\AItheoremhead[OpenAI Codex]
Let $G$ act continuously by isometries on $(M,d,\0)$, fixing $\0$.
Consider the following conditions.
\begin{enumerate}
\item The action is metrically amenable.
\item $\mu_{\0}\notin K_{\mu_a}$ for some $a\in M\setminus\{\0\}$.
\item There exist $a\ne\0$, a finite set $F\subseteq M$ and
$\varepsilon>0$ such that for every $b\in Ga$ there is $x\in F$
with $d(b,x)\le d(b,\0)+d(x,\0)-\varepsilon$.
\end{enumerate}
Conditions (2) and (3) are equivalent. If $\widetilde M$ is HNS,
then (2) implies (1). If $\widetilde M$ is WAP, all three conditions
are equivalent.
\end{prop}
\begin{proof}
Since $K_{\mu_a}=\overline{\mu(Ga)}^{w^*}$, the equivalence of
(2) and (3) follows from the pointwise topology and the equality
\[
 |\mu_{\0}(x)-\mu_b(x)|=d(x,\0)+d(b,\0)-d(b,x).
\]

Suppose (2) holds and $\mu_a$ is amenable, as is the case when
$\widetilde M$ is HNS. Take a fixed point $u\in Q_{\mu_a}$.
By (3), $\sum_{x\in F}(\mu_{\0}(x)-u(x))\ge\varepsilon$,
since this inequality holds on $\mu(Ga)$ and passes to its weak-star
closed convex hull. Thus $u\ne\mu_{\0}$. The fixed point $(u+\mu_{\0})/2$
is nonnegative everywhere, whereas $\mu_b(b)<0$ for $b\ne\0$.
This proves (1) (see \cite[Lemma~10.1]{Lupini-Lip}).

Conversely, assume that $\widetilde M$ is WAP and take a fixed
point $u\in C\setminus\mu(M)$. Choose $x$ with $u(x)\ne\mu_{\0}(x)$.
The translates of the evaluation at $x$ on $C$ form a relatively
weakly compact family, since restriction of continuous affine
functions to $\widetilde M$ is a linear isometry into
$C(\widetilde M)$. Their weakly closed convex hull is weakly
compact by Krein's theorem. The translations are norm isometries,
so Theorem~\ref{Ryll-Na}, applied to $G_{\mathrm{disc}}$, gives
an invariant continuous affine function $A$ in this hull.
Every translate agrees with the evaluation at the two fixed
points. Hence $A(u)\ne A(\mu_{\0})$. As $C$ is the weak-star closed
convex hull of $\mu(M)$, we have $A(\mu_a)\ne A(\mu_{\0})$ for
some $a\in M$.
By invariance and continuity, $\mu_{\0}\notin K_{\mu_a}$.
\end{proof}

Compare condition (3) with the finite-set criterion for the horomap
to be an embedding in \cite[Remark~2.2]{Daniil}. There the inequality
is required at every center and outside every ball about it.
Here we need it only at $\0$ and on a single orbit.

For the embedding case of Question~\ref{q:MetrAmen}, if $M\ne\{\0\}$,
$\widetilde M$ is HNS and $\mu$
is a topological embedding, the action is metrically amenable.
Indeed, continuity of $\mu^{-1}$ at $\mu_{\0}$ alone gives (2),
since $d(ga,\0)=d(a,\0)$. Another sufficient condition for (2)
is $\operatorname{diam}(Ga)<2d(a,\0)$ for some $a\ne\0$.
Indeed, take $F=\{a\}$ in (3).

For the unit ball of a nonzero uniformly convex Banach space,
take $\|a\|=1$ and $F=\{a,-a\}$ in (3). For every unit vector $b$,
one of $\|b-a\|,\|b+a\|$ is at least $1$, so uniform convexity
bounds the other by $2-\varepsilon$ for some $\varepsilon>0$
independent of $b$. Thus for $V=L_p(\lambda)\ne\{0\}$, $1<p<\infty$,
the action of every subgroup of $\Is_{\mathrm{lin}}(V)$ on $B_V$
is metrically amenable by Corollary~\ref{c:StableBanach}.
For $p=1$ this may fail, as the example of $B_{\ell_1(\Gamma)}$
with $\Gamma$ infinite shows \cite[Proposition~10.4]{Lupini-Lip}.

For HNS systems we obtain a criterion by allowing arbitrary metric
functionals in place of the internal ones in Proposition~\ref{p:horo-fixed}(2).

\begin{prop} \label{p:horo-HNS} \AIproofmark[OpenAI Codex]
Let $G$ act continuously by isometries on $(M,d,\0)$, fixing $\0$.
Put $K=\widetilde M$ and $p=\mu_{\0}$. If $K$ is HNS, the following
conditions are equivalent.
\begin{enumerate}
\item The action on $M$ is metrically amenable.
\item $p\notin K_h=\overline{Gh}$ for some $h\in K$.
\item $K$ contains a minimal $G$-subsystem different from $\{p\}$.
\end{enumerate}
For the implication \textup{(1) $\Rightarrow$ (2)} it suffices that $K$ be tame.
\end{prop}
\begin{proof}
Every $K_h$ contains a minimal subsystem, and the only minimal
subsystem containing $p$ is $\{p\}$. This gives (2) $\Leftrightarrow$ (3).

Assume (2) and let $K$ be HNS. By Fact~\ref{f:measure} the weak-star
closed convex hull $Q_h$ of $K_h$ contains a fixed point $u$.
Since $p\in\operatorname{ext} C$ and $p\notin K_h$, Milman's theorem
gives $p\notin Q_h$. Thus $(u+p)/2$ is a fixed point in
$C\setminus\mu(M)$ as in the proof of Proposition~\ref{p:horo-fixed}.

Conversely, let $K$ be tame and suppose that $\{p\}$ is its only
minimal subsystem. Every minimal subsystem of $K^n$ projects onto
$\{p\}$ in each coordinate. Hence the orbit closure of every finite
tuple contains $(p,\ldots,p)$. Equivalently, there is a single net
$(g_i)$ in $G$ such that $g_i h\to p$ for every $h\in K$.

Let $u\in C$ be fixed and choose $\nu\in P(K)$ with barycenter $u$
(Proposition~\ref{bar}(2)(a)). For $x\in M$ the translates of
$E_x\colon K\to\R$, $E_x(h)=h(x)$, form a bounded tame family by
Theorem~\ref{t:tame-f}. Since $E_x\circ g_i\to p(x)$ pointwise,
Proposition~\ref{p:tame-integrals} gives
\[
 u(x)=(g_i u)(x)=\int_K E_x(g_i h)\,d\nu(h)\longrightarrow p(x).
\]
Thus $u=p$, proving (1) $\Rightarrow$ (2).
\end{proof}

For the passage to the limit under the integral see also
D.M.~Hoffmann and K.~Krupi\'nski~\cite[Lemma~4.3]{HK-Ellis26}.
Compare also Haydon's property of tame functions in our joint work
with E.~Glasner~\cite[Proposition~8.13, arXiv version]{GM-AffComp13}.

\begin{example} \label{ex:horo-HNS} \AIproofmark[OpenAI Codex]
In Proposition~\ref{p:horo-HNS}(2) one cannot in general take
$h=\mu_a$, even for $G=\Z$ and a countable bounded complete metric space.

Let $M=\{\0\}\cup A\cup B$, where $A=\{a_i:i\in\Z\}$ and
$B=\{b_i:i\in\Z\}$ are disjoint copies of $\Z$. Set $d(\0,x)=1$
for $x\ne\0$ and give distinct points of each copy distance $2$.
Put $d(a_i,b_j)=1$ if $i\le j$ and $2$ otherwise. All nonzero
distances are $1$ or $2$, so the triangle inequality holds and
$M$ is complete. The simultaneous shift of both indices fixes $\0$
and generates an isometric $\Z$-action.

Put $p=\mu_{\0}$, $q=\ch_A$ and $r=\ch_B$. On its own copy
$\mu_x$ equals $1$ except at $x$, where it equals $-1$. Moreover,
$\mu_{a_i}(b_j)=\mu_{b_j}(a_i)$ is $1$ for $i>j$ and $0$ otherwise.
Hence
\[
 (\mu_{a_i},\mu_{b_i})\longrightarrow
 \begin{cases}
 (p,r) & \text{as } i\to+\infty,\\
 (q,p) & \text{as } i\to-\infty.
 \end{cases}
\]
Thus $\widetilde M=\mu(M)\cup\{q,r\}$. Each $\mu_x$ with $x\ne\0$
is isolated by its value at $x$. Hence $\widetilde M$ is scattered
and therefore HNS (Lemma~\ref{d:HNS}). Both $q$ and $r$ are fixed
and lie outside $\mu(M)$, yet $p\in K_{\mu_x}$ for every $x\in M$.
Thus (1) need not imply (2) in Proposition~\ref{p:horo-fixed} for HNS systems.

The orbit closures $\overline{\mu(A)}$ and $\overline{\mu(B)}$
meet only at $p$. Each is a copy of the familiar two-point
compactification of $\Z$, an HNS cascade which is not WAP
(see~\cite[Examples~7.19(1),(2)]{Me-FRepres03}
and~\cite[Example~5.10, arXiv version]{GM-Event-tame16}).
\end{example}

\begin{exer}\label{ex:ball-orbits}
Let $\Gamma\ne\varnothing$ and $G\leq\Is_{\mathrm{lin}}(\ell_1(\Gamma))$
over the reals. Show that the action on $B_{\ell_1(\Gamma)}$ is
metrically amenable iff the permutation action induced by $G$ on
$\Gamma$ has a finite orbit. Compare \cite[Proposition~10.4]{Lupini-Lip}
and the following theorem.
\end{exer}

\begin{thm} \label{p:horo-tree}
\AItheoremhead[OpenAI Codex]
Let $G$ act continuously by isometries on a real tree $M$, fixing
the root $\0$. Then $\widetilde M$ is Hilbert representable.
The action on $M$ is metrically amenable iff $M\setminus\{\0\}$
contains a finite orbit.
\end{thm}
\begin{proof}
Put $r_x=d(x,\0)$. The length of $[\0,x]\cap[\0,y]$ is
$s(x,y)=(r_x+r_y-d(x,y))/2$. The kernel $k(x,y)=1-e^{-s(x,y)}$
is positive semidefinite. Indeed, for finitely many points subdivide
the union of their root segments at the endpoints and branch points.
Give each edge with endpoint distances $p<q$ from $\0$ the weight
$e^{-p}-e^{-q}$. The weighted inner product of the characteristic
functions of the edge sets of $[\0,x]$ and $[\0,y]$ is $k(x,y)$.

Thus there are vectors $v_x$ with dense linear span in a Hilbert
space $H$ and $\langle v_x,v_y\rangle=k(x,y)$. They belong to $B_H$.
Invariance and continuity of $k$ give a strongly continuous
orthogonal representation $v_x\mapsto v_{gx}$. On $B_H$ the
scalar products with the $v_x$ determine the weak topology. Since
\[
 \langle v_a,v_x\rangle=1-\exp((\mu_a(x)-r_x)/2)
\]
is an invertible continuous change of coordinate on $[-r_x,r_x]$,
$\widetilde M$ is $G$-isomorphic to the weak closure of
$\{v_a:a\in M\}$. In particular, $\widetilde M$ is WAP.

By Proposition~\ref{p:horo-fixed}, metric amenability gives
an orbit $Ga$ such that every $[\0,b]$, $b\in Ga$, agrees up to
distance $\varepsilon/2$ from $\0$ with one of the finitely many
segments $[\0,x]$, $x\in F$. Thus the point at that distance
on $[\0,a]$ has finite orbit. Conversely, for a finite orbit
$Ga$ with $a\ne\0$ take $F=Ga$ and $\varepsilon=2r_a$ in
condition (3) of that proposition.
\end{proof}

\begin{remark} \label{r:nonpointed}
For a continuous isometric action of $G$ on $M$ the base point
$\0$ need not be fixed. In this case put
\[
 T_g\delta_x=\delta_{gx}-\delta_{g\0},\qquad
 (gu)(x)=u(g^{-1}x)-u(g^{-1}\0).
\]
Here $T_g$ is the linear part of the affine extension
$v\mapsto T_gv+\delta_{g\0}$ on $\mathcal F(M)$
\cite[\S4.1]{CD23}. Indeed, $T_g$ sends $\delta_x-\delta_y$
to $\delta_{gx}-\delta_{gy}$, preserving the molecule norm.
The representation is strongly continuous by density.
The corresponding dual action satisfies $g\mu_a=\mu_{ga}$ and is
jointly weak-star continuous on the dual ball by
Fact~\ref{f:DualActionGen}. Equivalently, one may work with
Lipschitz functions modulo constants.

For bounded stable $d$, the flow $\widetilde M$ is still WAP.
Indeed, the factor map $\g M\to\widetilde M$, $t\mapsto t-t(\0)$,
is equivariant for the displayed action. Now apply
Remark~\ref{r:stable-Gr}.
\end{remark}

\section*{Notes to Chapter~\thechapter}

The Arens--Eells norm~\cite{AE} of a molecule is the least cost of
transporting its positive part to its negative part~\cite{Ver,MPV,Ost2-Med}.
The modern theory of Lipschitz-free spaces owes much to
N.~Weaver~\cite{Weaver} and to G.~Godefroy and N.J.~Kalton~\cite{Godefroy-Kalton}.

V.G.~Pestov~\cite{Pe-free} was among the first to apply free Banach
spaces to representations of topological groups. The simple formula
$U_g\delta_x=\delta_{gx}$ turns a continuous isometric action fixing
a point into a strongly continuous linear isometric representation.

I.~Ben Yaacov~\cite{BenTopom08,BenTopom} introduced topometric spaces
in connection with continuous logic. The dual representation of compact
spaces with a bounded lower semicontinuous metric goes back to
J.E.~Jayne, I.~Namioka and C.A.~Rogers~\cite{JNR90}.
M.~Raja's proof~\cite{Raja24} brings out the connection with
Lipschitz-free spaces. E.~Matou{\accent20 s}kov\'a's extension
theorem~\cite{Matouskova00} gives norm attainment for finitely
supported molecules. Compare Remark~\ref{r:nonattainment}.

M.~Lupini~\cite{Lupini-Lip} recently answered several questions
from my paper~\cite{Me-Lip25}. Once the continuous $1$-Lipschitz
functions recover the metric, the topometric free space is canonically
isometric to the classical one. Where does the topology enter?
It singles out the norming subspace $\Lip_0(M,d,\tau)$ of the dual,
which can even be incomplete (Example~\ref{e:ForTopometricRevised}).

For bounded separable spaces the Gromov compactification is
D.J.H.~Garling's space of metric types~\cite{Garling}. Answering
V.G.~Pestov's question, T.~Ibarluc\'ia and I~\cite{IbMe20} proved its
maximality for the Urysohn sphere under its full isometry group
(Theorem~\ref{t:Urys}).

Even for bounded spaces the horomap can fail to be an embedding.
A.~Daniilidis, M.I.~Garrido, J.A.~Jaramillo and S.~Tapia-Garc\'ia~\cite{Daniil}
gave a finite-set criterion. Compare the condition on a single orbit
in Proposition~\ref{p:horo-fixed}.

Lupini~\cite[\S10]{Lupini-Lip} showed that even for bounded stable
metrics $\mu_{\0}$ may be the only fixed point in the affine
horocompactification. For HNS systems the distinction between
internal and arbitrary metric functionals is essential
(Proposition~\ref{p:horo-HNS} and Example~\ref{ex:horo-HNS}).
The $\ell_1$-ball and rooted real trees give two finite-orbit
criteria for metric amenability (Exercise~\ref{ex:ball-orbits} and
Theorem~\ref{p:horo-tree}).

\chapter{Selected topics} \label{ch:selected}

\section{Actions by automorphisms and Banach representations} \label{s:automorphisms}

We follow \cite{Me-AutComp} and give some further results.
Throughout this section the groups are Hausdorff and the actions are jointly continuous. By representability we mean the existence of a proper representation in the sense of Definition~\ref{d:repr}.

\begin{pr} \label{pr:conj}
Let $\K$ be a class of Banach spaces, for instance the reflexive,
Asplund or Rosenthal spaces. Which actions of a topological group $G$
on a topological group $X$ by automorphisms are representable on a
space $V\in\K$? In particular, what about the actions of groups on
themselves by conjugation?
\end{pr}

This is a special case of Problem~\ref{pr:GenActRepr2}.
Write $G_c$ for $G$ endowed with the conjugation action
$\pi_c\colon G\times G_c\to G_c$, $(g,x)\mapsto c_gx=gxg^{-1}$.

Every action by automorphisms is Banach representable by
Theorem~\ref{t:C=R} and Corollary~\ref{c:aut}.
For second countable $X$ the criterion for
reflexive, Asplund or Rosenthal representability is that $\WAP(X)$,
$\Asp(X)$ or $\Tame(X)$, respectively, separate points from closed sets.
Indeed, for necessity take the weak-star closure of the image in a dual
ball. Conversely, the corresponding compactifications give a product
embedding. Apply Theorems~\ref{c-waplight} and~\ref{t:Bomba}(1) to
obtain an embedding into a product of representable systems. Retain
countably many coordinates by Lemma~\ref{l:t-products} and use
Proposition~\ref{Appr=Repr} and Lemma~\ref{l:sum}.

For a compact group $X$ the action by automorphisms is Rosenthal
representable iff $X$ is metrizable and the action is equicontinuous.
In this case it is even Hilbert representable
\cite[Proposition~4.1 and Theorem~4.2]{Lupini-Aff}.

For a second countable locally compact or second countable
non-archimedean group $G$ the left action on $G$ is Hilbert
representable. Conjugation on $\SL_n(\R)$, $n\geq2$, is Rosenthal
representable but fails to be Asplund representable
(Theorem~\ref{t:SL} and Corollary~\ref{c:linear-conj}).
Even Rosenthal representability fails for some Lie groups and some
locally compact Polish non-archimedean groups
(Corollaries~\ref{c:notTame1} and~\ref{c:notTame2}).

\begin{pr} \label{pr:conj-alg}\openquestionindex{pr:conj-alg}{compactifications and function algebras for conjugation} \cite[Problem~1.7]{Me-AutComp}
For the conjugation action $G\times G_c\to G_c$, study
\begin{enumerate}
\item the greatest $G$-compactification $\beta_G G_c$ of $G_c$,
\item the algebras $\RUC(G_c),\Tame(G_c),\Asp(G_c),\WAP(G_c)$,
\item when the conjugation action is Rosenthal representable.
\end{enumerate}
What about the following groups?
\begin{itemize}
\item[(a)] $\GL_2(\R)$ and $\SL_2(\R)$,
\item[(b)] the unitary group $U(\ell_2)$ with the strong operator topology,
\item[(c)] the symmetric group $S_\infty$ of the discrete space $\N$,
\item[(d)] $\Is(\mathbb U)$ for the Urysohn universal metric space,
\item[(e)] $\Is(\mathbb U_1)$ for the Urysohn sphere.
\end{itemize}
In (c)--(e) we use the topology of pointwise convergence.
\end{pr}

For a second countable locally compact $G$ with a compact open normal
subgroup, $G_c$ is Rosenthal representable iff $G$ is SIN, equivalently
iff $G_c$ is Hilbert representable \cite[Theorem~9.3]{Lupini-Aff}.

\subsubsection*{The greatest compactification of the conjugation action}

We return to Question~\ref{q:list1}(a). For the natural action of
$G=\Is(M)$ on $M=\mathbb U_1$ or $\mathbb U$, T.~Ibarluc\'ia and
I proved that $\beta_G M=\gamma M$ (see \S\ref{s:Grom},
Theorems~\ref{t:Urys} and~\ref{t:Urys_1}). There we compared the
distances of two points to the same finite set $F$.

Here the phase space is $G_c$. Since $(c_gx)^k=gx^kg^{-1}$,
conjugation moves a marked point together with its entire orbit.
We will therefore compare the distances between the points $x^ka$,
$a\in F$, $k\in\Z$. This leads to the following description, also
valid for permutations and unitaries.

Write $\rho\colon G\to\rho(G)$ for the Roelcke compactification.
It is a proper $G$-compactification of $G_c$ by
Corollary~\ref{t:Roelcke}. We give $\rho(G)^\Z$ the diagonal action.

\begin{thm}[Greatest compactification of $G_c$] \label{t:conj-powers}
\AItheoremhead[OpenAI Codex]
Let $G=S_\infty$, $U(\ell_2)$ or $\Is(\mathbb U_1)$. Then
\[
 \beta_G G_c\simeq
 \overline{\{(\rho(x^k))_{k\in\Z}:x\in G\}}
 \ \subseteq\ \rho(G)^\Z .
\]
Equivalently, $\RUC(G_c)$ is the uniformly closed unital algebra
generated by the functions $x\mapsto u(x^k)$, $u\in\UC(G)$, $k\geq1$.
The compactification is metrizable. On this compactification the
coordinates $1,\ldots,N$ do not determine coordinate $N+1$ for any
$N\geq1$.
\end{thm}

The following are concrete models of the compacta in this theorem.
Shift invariance means invariance under simultaneous translation of
the integer indices. We use pointwise convergence throughout.
\begin{enumerate}
\item For $S_\infty$ take all shift-invariant equivalence relations on
$\Z\times\N$ restricting to equality on each slice. The relation for
$x$ is given by $(k,a)\sim(l,b)$ iff $x^ka=x^lb$.
\item For $U(H)$, $H=\ell_2$, take all positive definite functions
$T\colon\Z\to B(H)$ with $T_0=I$, using the weak operator topology.
Thus $[T_{k_j-k_i}]_{i,j=1}^m\geq0$ for every finite list of integers.
The image of $x$ is $T_k=x^k$.
\item For $\Is(\mathbb U_1)$ take all shift-invariant pseudometrics
on $\Z\times\mathbb U_1$ of diameter at most one which induce $d$ on
each slice. The image of $x$ is given by
$((k,a),(l,b))\mapsto d(x^ka,x^lb)$.
\end{enumerate}
In (1) and (3) $g$ acts by replacing the arguments $a,b$ by
$g^{-1}a,g^{-1}b$. In (2) it acts by simultaneous conjugation.
One can also write $T_k=V^*U^kV$ with $V\colon H\to L$ an isometry
and $U$ unitary on $L$. Indeed, complete the formal copies of $H$
with the indicated Gram matrices, factoring out the null space, and
take the shift and the inclusion of the zeroth copy. For instance,
the flip and the quarter turn on $H\oplus H$ both compress to zero
on the first summand, while their squares compress to $I$ and $-I$.

\begin{proof}[Proof of Theorem~\textup{\ref{t:conj-powers}}]
The first-power coordinates in these models give the familiar Roelcke
compactifications by partial bijections, contractions and bi-Kat{\accent20 e}tov
functions, respectively \cite[Examples~2.6, 2.8 and~2.10]{BenTs}.
Inversion preserves the Roelcke uniformity, so positive powers suffice.

For a nonempty finite set $F$ of points of the underlying space $M$ put
\[
 P_F(x)=\big(q(x^ka,b)\big)_{k\in\Z,\ a,b\in F},
\]
where $q$ denotes the equality indicator, the inner product or the
distance. For complex values take both real components. These data
give all pairwise comparisons of the marked orbit points by shifting
the indices. Write $D_F$ for the space of all such abstract data on
$\Z\times F$ subject to the conditions above. In the Hilbert case
require shift-invariant positive semidefinite Gram matrices with the
prescribed Gram matrix on each slice. In the next two steps we allow
also $M=\mathbb U$, with finite distances and no diameter bound.

\smallskip
\noindent\emph{Step 1. Comparing two realizations.}
Given $f\in\RUC(G_c)$ and $\alpha>0$, choose $F$ so that
$|f(c_hx)-f(x)|<\alpha$ for all $x$ whenever $h$ fixes $F$ pointwise.
In the metric cases choose $0<\delta<1$ so that moving each point
of $F$ by at most $\delta$ suffices. We claim that
\[
 P_F(x)=P_F(y)\quad\Longrightarrow\quad |f(x)-f(y)|\leq2\alpha.
\]
In the metric cases it suffices that $\Delta(P_F(x),P_F(y))\leq\delta$,
where $\Delta$ is the supremum of the absolute coordinate differences,
possibly infinite.

For permutations identify the two marked orbits by $x^ka\mapsto y^ka$
for all $k,a$ and take disjoint copies of their complements. For
unitaries identify the closed linear spans by the same rule and take
the orthogonal sum of their complements. In both cases $x,y$ induce
a common transformation of the resulting space. In the metric cases
join two copies of $M$ by edges of length $\delta$ from $x^ka$ to
$y^ka$ for every $k,a$. Take path distances, truncated at one for
the sphere. Corresponding distances differ by at most $\delta$,
so a detour through the other copy cannot shorten a distance.
The transformation acting as $x,y$ on the two copies permutes the edges.

Choose finite tests at $x,y$ ensuring an error less than $\eta$ in
$f$. Embed the two finite configurations together with their images
and the marks back into $M$, keeping the first marks fixed. For vectors
use their finite-dimensional span. The prescribed partial transformation
extends to some $w\in G$ by ultrahomogeneity. Similarly the two
embeddings on the tested configurations extend to $h_1,h_2\in G$
fixing $F$, or moving it by at most $\delta$. Then $h_i^{-1}wh_i$
pass the respective tests. Thus $|f(x)-f(y)|\leq2\alpha+2\eta$.
Let $\eta\downarrow0$.

\smallskip
\noindent\emph{Step 2. Realizing convergent data.}
Every $P\in D_F$ is realized. More precisely, if $P_m\to P$ pointwise
in $D_F$, then there are $z_m,z\in G$ such that
\begin{equation}\label{eq:conj-lift}
 P_F(z_m)=P_m,\qquad P_F(z)=P,\qquad z_m\longrightarrow z.
\end{equation}
For permutations take the quotient of $\Z\times F$ by the prescribed
equivalence relation and add countably many fixed points. For unitaries
use the Gram construction above and add an infinite-dimensional separable
summand on which the shift acts identically. Give the extra points or
basis vectors the same labels in all models.

For the metric cases we spell out a version of the Kat{\accent20 e}tov
construction \cite[\S3]{Usp-sub} in which the labels are independent
of the data. Start with the prescribed pseudometric on $\Z\times F$.
At each stage, for every nonempty finite list of old labels $b_i$ and
nonnegative rational numbers $r_i$, adjoin a label for the function
\[
 p(u)=\min_i\{r_i+c+d(b_i,u)\},\qquad
 c=\tfrac12\max_{i,j}\big(d(b_i,b_j)-r_i-r_j\big)_+ ,
\]
truncating $p$ at one for the sphere. This function is $1$-Lipschitz
and $p(u)+p(v)\geq d(u,v)$ by the choice of $c$. Identify old points
with their distance functions and use the sup distance
(Lemma~\ref{l:Katetov}). For two such functions the sup distance
is attained on the union of their supports. Indeed, if $p(u)>p'(u)$,
use a support point attaining the minimum for $p'(u)$ and the Lipschitz
inequality for $p$. Interchange the functions for the other inequality.
Thus every finite distance matrix depends continuously on the initial
data even when labels coalesce. Shifting the supports extends the shift
bijectively at each stage.

After countably many stages take the metric quotient and complete.
The shift extends to a surjective isometry. Every admissible finite
one-point extension is approximately realized. Indeed, for exact
admissible values on old points $c=0$ and the formula gives the required
values on the support. Approximate the support points by old points
and the values by rationals. Then $c$ tends to zero. For an exact
realization of positive distances $s_i$, first realize them within
$\epsilon<\min_i s_i$. Prescribe also distance $\epsilon$ from this
approximate point and approximate the enlarged prescription within
$\epsilon/2$. The triangle inequalities follow from the error bound.
Iteration gives a Cauchy sequence realizing the prescription in the
limit. A zero distance is immediate. This finite extension property
characterizes $\mathbb U_1$ or $\mathbb U$, respectively.

Identify the limit model with $M$, placing the marks at $F$.
We can match any finite list of labels and their shifts by isomorphisms
of the approximating models onto $M$, keeping the marks exact and
with errors tending to zero. For permutations the finite equality
patterns eventually agree. For vectors first project onto the common
span of $F$. The projections converge by the Gram matrix on a basis
of this span. Realize the residual Gram matrices by their positive
square roots, which converge, and extend the finite span isometries.
For metrics join the two finite lists by edges of length zero on
matching marks and of length equal to the maximum distance discrepancy
plus $1/m$ elsewhere. For each pair the sum of the edge lengths
dominates its discrepancy, also for two marks. Path distances therefore
preserve both metrics. Identify zero distances, truncate for the sphere
and use finite injectivity and ultrahomogeneity. A diagonal choice over
increasing lists gives convergence of the transported shifts on a dense
set, or on a total set of vectors, hence everywhere. This proves
\eqref{eq:conj-lift}.

\smallskip
\noindent\emph{Step 3. Maximality.}
Return to the three bounded cases. The indicated models are compact
by closedness of the defining conditions and compactness of the
coordinate ranges. In the unitary case two-by-two positivity gives
$\|T_k\|\leq1$. A fixed countable dense set of marks suffices by
uniform approximation in the arguments. Hence the models are metrizable.
Step~2 gives density of the image of $G$ by realizing each finite
set of marks. Every test is in $\RUC(G_c)$, since conjugation moves
only its two arguments, uniformly in $x$ and $k$.

Conversely, suppose $x_m,y_m$ have differences tending to zero on
each of the countably many tests. Choose $F$ among the dense marks
as in Step~1. Pass to a subsequence attaining the upper limit of
$|f(x_m)-f(y_m)|$. By compactness of $D_F$ pass further so that both
sets of data converge to the same $P$. Apply \eqref{eq:conj-lift}
to the interleaved sequence. The new representatives converge to a
single $z$. By continuity of $f$ and Step~1 the upper limit is at
most $4\alpha$. As $\alpha$ is arbitrary, $f$ is uniformly continuous
for the induced product metric and extends to the closure.
Now apply Stone--Weierstrass and Corollary~\ref{Gelf}.

Finally, exhaust the dense marks by finite sets containing a fixed
$a$ (a unit vector in the Hilbert case). Make $N+2$ copies of each
configuration, disjoint for permutations, with orthogonal spans for
vectors and with cross-distances one on the sphere. Keep the original
as copy zero. Let $x$ cycle the first $N+1$ copies, fixing the last,
and $y$ cycle all $N+2$ in the same order. Extend these prescriptions
to elements of $G$. Their first $N$ powers agree on the given marks
but the tests at $(a,a)$ for the next power differ by one.
Passing to limits proves the last assertion.
\end{proof}

For $G=\Is(\mathbb U)$ the comparison in the proof of
Theorem~\ref{t:conj-powers} gives a useful criterion. A bounded
continuous function $f$ on $G$ belongs to $\RUC(G_c)$ iff for every
$\eps>0$ there are a nonempty finite $F\subset\mathbb U$ and
$\delta>0$ such that for all $x,y\in G$,
\[
\sup_{k\in\Z,\ a,b\in F}|d(x^ka,b)-d(y^ka,b)|<\delta
\quad\Longrightarrow\quad |f(x)-f(y)|<\eps .
\]
Indeed, for necessity take $2\alpha<\eps$ in the comparison.
Conversely, conjugation by $h$ changes each of these distances
by at most $2\max_{a\in F}d(ha,a)$.

\begin{exer} \label{ex:ury-conj}
For $G=\Is(\mathbb U)$ show that $\beta_G G_c$ contains a copy
of $\beta\N$. Compare Theorem~\ref{t:conj-powers} for the Urysohn
sphere and Corollary~\ref{c:Urys} for the action on $\mathbb U$.
\end{exer}

\begin{prop} \label{p:conj-constants}
For each of the groups in Problem~\ref{pr:conj-alg}(b)--(e),
every nonconstant continuous real function on $G_c$ has an independent
sequence of conjugates. In particular,
\[
 \WAP(G_c)=\Asp(G_c)=\Tame(G_c)=\R\ch .
\]
\end{prop}
\begin{proof}
Choose $f(x_0)<r<s<f(x_1)$. By continuity there is a finite set $F$
such that agreement on $F$ with $x_0$ or $x_1$ ensures the corresponding
strict inequality. Put $D=F\cup x_0F\cup x_1F$. Choose $h_i\in G$,
$i\in\N$, so that the copies $h_iD$ are disjoint for permutations,
have mutually orthogonal spans for unitaries, or have all cross-distances
equal to a fixed positive number at least $\diam D$ for the Urysohn
spaces (one on the sphere). In the last case use universality for the
countable union and ultrahomogeneity for each copy.

For any finitely many indices and choices $\eta_i\in\{0,1\}$ the
prescriptions $yh_iv=h_ix_{\eta_i}v$, $v\in F$, extend simultaneously
to a single $y\in G$. Indeed, extend a partial permutation, an
orthogonal sum of isometries of finite-dimensional spans, or a finite
partial isometry, respectively. Thus the functions $f\circ c_{h_i^{-1}}$
are independent. Such a sequence is impossible for a function coming
from a tame compact system by Theorem~\ref{t:tame-f}. Now apply
Theorem~\ref{c-waplight} and Lemma~\ref{l:ourclasses}.
\end{proof}

For the representability question in (b)--(e) see Corollary~\ref{c:sym-conj}.
We treat the two matrix groups in (a) after Theorem~\ref{t:LinAreTame}.

\sk
\subsection{Representations on low complexity Banach spaces} \label{s:low-complexity}

\subsubsection*{Reflexive representability}

\begin{thm} \label{t:SL(2)}
	Let $G:=\SL_n(\R)$, where $n \geq 2$.
	Then the conjugation $G$-space $G_c$ is not reflexively representable.
\end{thm}
\begin{proof}
Suppose that $G_c$ is reflexively representable. Then it admits a
proper WAP compactification (Theorem~\ref{t:mywap}). By local
compactness the remainder is closed. Collapsing it gives the WAP
factor $Y=G_c\cup\{\infty\}$ (see also Theorem~\ref{t:LocCom-G}).
For $g_k=\operatorname{diag}(k^{-1},k,I_{n-2})$ and $x_m=I+mE_{12}$
we have $g_kx_mg_k^{-1}=I+(m/k^2)E_{12}$. Hence in $Y$
\[
 \lim_k\lim_m g_kx_mg_k^{-1}=\infty,\qquad
 \lim_m\lim_k g_kx_mg_k^{-1}=I .
\]
A continuous function on $Y$ separating these points contradicts the
double limit criterion (Definition~\ref{d:WAP}).
\end{proof}

\begin{prop} \label{t:n=1}
Let $\R^\times$ be the multiplicative group of nonzero reals. Then
	\begin{enumerate}
		\item 	the natural action $\a \colon \R^{\times} \times \R \to \R$ is not reflexively representable;
		\item for the "$ax+b$-group" $G:=\R \rtimes_{\a} \R^{\times}$ the $G$-space $G_c$ is not reflexively representable;
\item for $X=\R\cup\{\infty\}$, the one-point compactification of
$\R$, evaluation at $1$ identifies the enveloping semigroup $E(X)$
of the scalar action homeomorphically with $X$. With $pq=p\circ q$
the two additional elements satisfy $0\cdot\infty=\infty$ and
$\infty\cdot0=0$.
	\end{enumerate}
\end{prop}
\begin{proof}
(1) For $g_n=1/n$ and $x_m=m$ the two iterated limits of
$g_nx_m=m/n$ in $X$ are $\infty$ and $0$. Apply the argument of
Theorem~\ref{t:SL(2)}.

(2) Restrict conjugation to $\R^\times$ acting on the normal
subgroup $\R$.

(3) Every element of $E(X)$ fixes $0$ and $\infty$. For $t\in\R^\times$
the map $a\mapsto at$ extends continuously to $X$. Hence $p(1)$
determines $p(t)$ for all $t$. The evaluation image is compact and
contains $\R^\times$. The two added maps send $\R^\times$ to $0$
and $\infty$, respectively, giving the stated products.
\end{proof}

\subsubsection*{Asplund representability}

Nonsensitivity is necessary for Asplund representability of compact
$G$-spaces by Corollary~\ref{c:RNisHNS}.
Every expansive action on a nonempty uniform space $(X,\U)$ without
isolated points is sensitive. Indeed, expansiveness means that some
$\eps\in\U$ satisfies $(gx,gy)\notin\eps$ for some $g\in G$ whenever
$x\ne y$, and every nonempty open set contains two distinct points.
A hyperbolic toral automorphism is expansive and even fails to be
Rosenthal representable (see the proof of Theorem~\ref{t:Lebed}).

\begin{example} \label{e:w-m}
The action of $\R^\times$ on $\R$ in Proposition~\ref{t:n=1}(1)
is Asplund representable. Indeed, the enveloping semigroup of its
one-point compactification is metrizable by part~(3). Apply
Theorem~\ref{t:GMU} to this compact system and restrict to $\R$.
\end{example}

Recall from \S\ref{s:two-transitivity} that an action is \emph{algebraically 2-transitive}
if the diagonal action on $X^2\setminus\Delta$ is transitive.
It is weakly mixing if the action on $X^2$ is topologically transitive.

\begin{lem} \label{l:2tr-wm}
Let $(X,\U)$ be a nonempty separated uniform space.
If $X$ has no isolated points, every algebraically $2$-transitive
action on $X$ is weakly mixing. Every weakly mixing action on $X$ is
sensitive unless $X$ is a singleton
(cf.~\cite[Corollary~9.3]{GM-hns06}).
\end{lem}
\begin{proof}
In the first assertion $X^2\setminus\Delta$ is a dense orbit.
For the second, suppose $X$ has two distinct points and the action
is nonsensitive. Choose nonempty open $U,V$ with $U\times V$ disjoint
from some entourage $\eps$. Nonsensitivity gives a nonempty open $O$
all of whose translates are $\eps$-small. By weak mixing a translate
of $O^2$ meets $U\times V$, a contradiction.
\end{proof}

Recall the embedding of the affine group, with $v$ a column vector,
\[
 \R^n\rtimes\GL_n(\R)\longrightarrow\GL_{n+1}(\R),\qquad
 (v,M)\longmapsto\begin{pmatrix}M&v\\0&1\end{pmatrix}.
\]

\begin{prop} \label{t:GL} \
	\begin{enumerate}
		\item The action of $\GL_2(\R)$ on $\R^2$ is not Asplund representable.
		\item  The conjugation action of the affine group $\R^2 \rtimes \GL_2(\R)$ (and hence, also of $\GL_3(\R)$) is not Asplund representable.
	\end{enumerate}
\end{prop}
\begin{proof}
(1) A proper Asplund representation would give an HNS compact closure
by Corollary~\ref{c:RNisHNS}. Thus every nonempty subset admits relatively
open pieces with all translates arbitrarily small for the induced
uniformity, also on restriction to a subgroup.
On the line $Y=\{(y,1)^T:y\in\R\}$ the matrices
$\left(\begin{smallmatrix}a&b\\0&1\end{smallmatrix}\right)$,
$a\ne0$, act by all affine transformations. This action is
algebraically $2$-transitive, contradicting Lemma~\ref{l:2tr-wm}.

(2) Use (1), Remark~\ref{r:semid} and the above embedding.
\end{proof}

Part~(1) applies to $\GL_n(\R)$ acting on $\R^n$, $n\geq2$, by
restriction to a coordinate plane. Also, in the $ax+b$-group the
conjugation action of $(t,s)$ on the slice $(b,a)$, for fixed $a\ne1$,
is $b\mapsto sb+(1-a)t$. The same argument excludes Asplund
representability of this conjugation action.

\begin{lem} \label{l:SUC-stabilizer}
Let $G$ be a connected noncompact Lie group with simple Lie algebra
and finite center. Let $X$ be a $G$-space. If $x\in X$ has a
noncompact stabilizer, then every $f\in\SUC(X)$, in particular every Asplund
function, is constant on $Gx$.
\end{lem}
\begin{proof}
By Definition~\ref{d:SUC}(3), $F(g)=f(gx)$ belongs to $\SUC(G)$.
Indeed, take the orbit closure of the image of $x$ in the compact
SUC system. Choose $h_j\in G_x$ with $h_j\to\infty$, hence
$h_j\to_s\infty$ since the center is finite. As $F(gh_j)=F(g)$,
Veech's Theorem~\ref{t:veech} implies that $F$ is constant.
Now use Theorem~\ref{l:inclusions}(1).
\end{proof}

\begin{thm} \label{t:SL}
For every $n\geq2$ the following actions fail to be Asplund representable.
\begin{enumerate}
\item The natural linear action of $\SL_n(\Z)$ on $\R^n$.
\item The conjugation action of $\SL_n(\R)$ on itself.
\end{enumerate}
\end{thm}
\begin{proof}
(1) Restrict to the first coordinate plane and the subgroup
$\SL_2(\Z)\oplus I_{n-2}$. Consider the annulus
$D=\{v\in\R^2:1\leq\|v\|\leq2\}$. For any compatible
uniformity on $\R^2$ choose an entourage separating the compact set
$D$ from $\{v:\|v\|\geq3\}$. Every nonempty relatively open subset
of $D$ contains a rational vector $v$ and a vector $w\notin\R v$.
A primitive integral vector on $\R v$ extends to a matrix in
$\SL_2(\Z)$ as its first column. Conjugating $I+E_{12}$ by this
matrix gives a shear fixing $v$ whose powers send $w$ to infinity.
This contradicts hereditary nonsensitivity on $D$, necessary by
Corollary~\ref{c:RNisHNS} applied to the compact closure of a
proper Asplund representation.

(2) The stabilizer of $u=I+E_{12}$ contains $I+tE_{12}$ for all
$t\in\R$. By Lemma~\ref{l:SUC-stabilizer} Asplund functions cannot
separate the points of the nontrivial conjugacy class of $u$.
\end{proof}

\sk
\subsubsection*{Rosenthal representability and tameness}

\begin{thm} \label{t:LinAreTame}
\cite[Theorem~7.1]{GM-TC}, \cite[Theorem~3.12]{Me-AutComp}
The action of $\GL_n(\R)$ on the one-point compactification
$X_n=\R^n\cup\{\infty\}$ is tame. In particular, the linear action
on $\R^n$ is representable on a separable Rosenthal space.
\end{thm}
\begin{proof}
The action on $X_n$ is jointly continuous by Theorem~\ref{t:LocCom-G}.
We show that $\card E(X_n)\leq2^{\aleph_0}$.
Theorem~\ref{tame-eq} then gives a proper representation of $X_n$
on a separable Rosenthal space, which we restrict to $\R^n$.

Let $p\in E(X_n)$ be the pointwise limit of a net $g_i\in\GL_n(\R)$.
It fixes $0$ and $\infty$. Put $V_p=p^{-1}(\R^n)$. For $u,v\in V_p$
and scalars $a,b$ we have
\[
 g_i(au+bv)\longrightarrow ap(u)+bp(v)\in\R^n .
\]
Thus $V_p$ is a linear subspace and $p|_{V_p}$ is linear.
A basis of $V_p$ and its images determine $p$, giving the required
cardinal bound.
\end{proof}

The affine action on $\R^n$ is also Rosenthal representable.
Use, as before, the invariant hyperplane of vectors $(v,1)^T$ in the block
representation of the affine group.  %

\begin{cor} \label{c:linear-conj}
For every topological subgroup $G$ of $\GL_d(\R)$ the conjugation
action on $G_c$ is representable on a separable Rosenthal space.
\end{cor}
\begin{proof}
Apply Theorem~\ref{t:LinAreTame} to $M_d(\R)$, pull back along
the continuous homomorphism $g\mapsto(A\mapsto gAg^{-1})$ and
restrict the space embedding to $G$.
\end{proof}

This answers \cite[Question~3.20]{Me-AutComp} and
Problem~\ref{pr:conj-alg}(3) in case (a), as observed in
\cite[Corollary~2.3]{Lupini-Hom}.

\begin{remark} \label{r:partial-linear}
The semigroup $E(X_n)$ in Theorem~\ref{t:LinAreTame} is precisely
the semigroup of partial linear endomorphisms of $\R^n$
(cf.~\cite[Remark~7.4]{GM-TC}). To prove the converse, let
$f\colon V\to\R^n$ be linear. Choose decompositions
\[
 V=U\oplus\ker f,\qquad \R^n=V\oplus L,\qquad
 \R^n=f(V)\oplus B\oplus C
\]
and isomorphisms $b\colon\ker f\to B$, $c\colon L\to C$.
Then $g_m(u+k+l)=f(u)+m^{-1}b(k)+mc(l)$ defines an invertible
linear map. It tends to $f$ on $V$ and to $\infty$ off $V$.
The resulting $p$ has $V_p=V$ and $p(V)=f(V)$. The domain of the
partial composition corresponding to $pq=p\circ q$ is
$\{v\in V_q:q(v)\in V_p\}$.
\end{remark}

\subsubsection*{Conjugation on the two matrix groups}

\begin{prop} \label{p:matrix-conj-alg} \AIproofmark[OpenAI Codex]
Let $S=\SL_n(\R)$ and $G=S$ or $\GL_n(\R)$. If $n=2$, then
\[
\WAP(G_c)\subsetneqq\Asp(G_c)\subsetneqq\Tame(G_c)
\subsetneqq\RUC(G_c).
\]
For $n\geq3$ we have
\[
\begin{aligned}
\AP(G_c)&=\WAP(G_c)=\Asp(G_c)=LE(G_c)=\SUC(G_c)\\
        &=C_b(G)^S\subsetneqq\Tame(G_c)\subsetneqq\RUC(G_c),
\end{aligned}
\]
where $C_b(G)^S$ consists of the bounded continuous functions on $G$
invariant under conjugation by $S$.
\end{prop}
\begin{proof}
We use Theorem~\ref{l:inclusions}(1) and Lemma~\ref{l:ourclasses}.

\smallskip
\noindent\emph{The role of the centralizer.}
If $C_S(A)$ is noncompact, every $f\in\SUC(G_c)$ is constant on
the $S$-orbit of $A$ by Veech's theorem in the
form of Lemma~\ref{l:SUC-stabilizer}. Indeed,
restriction to $S$ preserves the SUC property by
Definition~\ref{d:SUC}(3).

For $n\geq3$ this applies to every $A$. Indeed, in real Jordan form
two or more blocks allow unbounded positive block scalings of total
determinant one. A single block in these dimensions has a nonzero
nilpotent part $N$, also for a conjugate pair of nonreal eigenvalues.
Then $I+tN\in C_S(A)$. Conversely, every $f\in C_b(G)^S$ is AP.
Its $G$-orbit has at most two elements, since every matrix of positive
determinant is a scalar multiple of an element of $S$.

For every $n\geq2$, as in Theorem~\ref{t:SL}(2), SUC functions
are constant on the nontrivial $S$-orbit of $I+E_{12}$, whereas
tame functions separate its points by Corollary~\ref{c:linear-conj}.

\smallskip
\noindent\emph{An Asplund function which is not WAP $(n=2)$.}
Use the Euclidean operator norm and the function
$\phi(s)=\cos(\log(1+\log\|s\|))$ of
Corollary~\ref{c:SL_n} and the example following it, now defined
also for $|\det s|=1$. Put
$J=\left(\begin{smallmatrix}0&-1\\1&0\end{smallmatrix}\right)$.
For a matrix $A$ with nonreal eigenvalues write
\[
 a=\tfrac12\operatorname{tr}A,\qquad b=\sqrt{\det A-a^2},\qquad
 A=aI\pm b\,sJs^{-1},\quad s\in S .
\]
Indeed, $D=(A-aI)/b$ satisfies $D^2=-I$. Take the columns
$e_1,\pm De_1$ with positive orientation and normalize the determinant
to one. This gives a continuous choice of $s$, unique modulo right
multiplication by $C_S(J)=\mathrm{SO}(2)$.

Choose $0\leq\chi\leq1$ continuous with compact support in
$\R\times(0,\infty)$ and $\chi(0,1)=1$. Put
$f(A)=\chi(a,b)\phi(s)$ on this open set and zero elsewhere.
The cutoff ensures continuity. For $g\in G$ put
$\widehat g=g/\sqrt{|\det g|}$. Then
\[
 f(gAg^{-1})=\chi(a,b)\phi(\widehat g s).
\]
Indeed, for negative determinant one can multiply $\widehat g s$
on the right by the reflection $\operatorname{diag}(1,-1)$, which
changes the sign of $J$ under conjugation and preserves the norm.
Since $|\log\|uv\|-\log\|v\||\leq\log\|u\|$ for matrices of
absolute determinant one, $f\in\RUC(G_c)$.

The cyclic compactification $X_f$ is norm separable. In fact it is
contained in the union of the constant functions and the functions
$g\mapsto t\phi(\widehat g s)$, $0\leq t\leq1$, $s\in S$.
To see this, pass to a subnet on which $t$ converges and $s$ converges
in the one-point compactification of $S$. If $s\to\infty$, then
$\log\|s\|\to\infty$ and $\phi(\widehat g s)-\phi(s)\to0$ for each
fixed $g$ by the same estimate. For finite $s$ the displayed family
depends norm continuously on $(t,s)$, using the estimate for right
multiplication. The norm entourages $\|u-v\|_\infty\leq\eps$ are
pointwise closed. Hence $X_f$ is norm fragmented by
Lemma~\ref{l:unif-lind-fr} and $f\in\Asp(G_c)$ by
Theorem~\ref{r:hierarchy}. Pulling back along $s\mapsto sJs^{-1}$
gives $\phi|_S\notin\WAP(S)$, as required.

\smallskip
\noindent\emph{A nontame RUC function $(n\geq2)$.}
Choose a binary sequence $(a_j)_{j\geq0}$ containing every finite
binary word. Let $\psi$ interpolate the values $\psi(j)=a_j$ linearly.
Put $f(A)=\psi(\log\max\{1,\|A-I\|\})$. Conjugation by $h$ changes the
argument by at most $\log(\|h\|\,\|h^{-1}\|)$, so $f\in\RUC(G_c)$.
For $D_j=\operatorname{diag}(e^{j/2},e^{-j/2})\oplus I_{n-2}$ and
$A_m=I+e^mE_{12}$ we have $f(c_{D_j}A_m)=a_{j+m}$ for $j,m\geq0$.
Thus the translates are independent. They would remain independent
on any compact system from which $f$ comes, excluding tameness by
Theorem~\ref{t:tame-f}.
\end{proof}

\filbreak
\nt\textbf{Remark.}\enspace
Let $G=\GL_n(\R)$ and $S=\SL_n(\R)$. For odd $n$ every $g\in G$
is a scalar multiple of an element of $S$, so $C_b(G)^S=C_b(G)^G$.
For even $n=2m$ there are almost periodic functions on $G_c$ which
are not class functions. Indeed, on the open set of matrices $A$ with
$2m$ distinct nonreal eigenvalues choose eigenvectors $z_1,\ldots,z_m$
for the eigenvalues in the upper half-plane. Put
\[
\epsilon(A)={\sgn}\det(\Re z_1,\Im z_1,\ldots,\Re z_m,\Im z_m).
\]
The columns form a real basis. Rescaling the eigenvectors or permuting
the pairs preserves its orientation. Local continuous choices of
eigenvectors show that $\epsilon$ is locally constant.
Let $\Delta(A)$ be the discriminant of the characteristic polynomial.
Put $f(A)=\epsilon(A)|\Delta(A)|/(1+|\Delta(A)|)$ on this open set
and zero elsewhere. This gives a continuous function since $\Delta$
vanishes on the boundary (a conjugate pair can reach the real axis
only by coalescing). Now $f(gAg^{-1})=({\sgn}\det g)f(A)$, so $f$
has a two-point orbit.
For the underlying complex orientation see \cite[Corollary~4.2]{Gompf04}.
Compare also the description of the conjugation quotient in
\cite[Proposition~4.8]{CFLO16}.

For either matrix group in Problem~\ref{pr:conj-alg}(a) even the
invariant factor of $\beta_G G_c$ contains $\beta\N$. Indeed, on
$A_n=\operatorname{diag}(n,n^{-1})$, $n\geq1$, bounded continuous
functions of the trace interpolate every bounded sequence. Yet
$A_n^{-k}A_{n+1}^k\to I$ for every fixed $k\in\Z$. Alternating
values on the $A_n$ show that even all the Roelcke powers together
give a strictly smaller compactification.

Here is an averaging description of $\beta_G G_c$ in case (a).
Let $\beta G$ denote the Stone--{\accent20 C}ech compactification
of the underlying space. Take probability measures $\mu_n$ with
continuous compactly supported Haar densities on $S=\SL_2(\R)$
and supports shrinking to $I$. Then $\beta_G G_c$ is the closure in
$P(\beta G)^\N$ of the image of
\[
 A\longmapsto\big((s\mapsto sAs^{-1})_*\mu_n\big)_{n\geq1}.
\]
Indeed, testing each coordinate against $u\in C_b(G)$ gives a
continuous function. Its oscillation under conjugation by $h\in S$
is bounded by $\|u\|_\infty$ times the $L^1$ change of the density
under right translation, which tends to zero as $h\to I$. Near $I$
in $\GL_2(\R)$ replace $h$ by $\widehat h$. Conversely the averages
of each RUC function converge to it uniformly. Thus the tests
generate $\RUC(G_c)$, giving the asserted compactification with
its induced action by Corollary~\ref{Gelf}.

\subsubsection*{Automorphisms of compact groups}

\sk

\begin{thm} \label{t:Lebed}
For every $n\geq2$ there exists an automorphism of the torus $\T^n$
whose cascade is not Rosenthal representable.
\end{thm}
\begin{proof}
Every hyperbolic toral automorphism has positive entropy. Take
$B=\left(\begin{smallmatrix}2&1\\1&1\end{smallmatrix}\right)$
and $A=B\oplus I_{n-2}$. Projection onto the first two coordinates
gives the hyperbolic factor defined by $B$. Thus the cascade of $A$
has positive entropy and cannot be tame by Kerr and Li
\cite[Propositions~3.9(2) and~6.4(2)]{KL}. Apply Theorem~\ref{tame-eq}.
\end{proof}

\begin{remark} \label{r:Lebed}
By Lebedev~\cite[Theorem~2]{Leb}, for $A\in\GL_n(\Z)$ the
corresponding cascade on $\T^n$ is tame iff $A^k=I$ for some $k\geq1$.
Indeed, finite order gives equicontinuity.
\end{remark}

\begin{exer} \label{ex:toral-shear}
Let $\T=\R/\Z$ and $T(x,y)=(x+y,y)$ on $\T^2$. Show directly,
without using Lebedev's theorem, that this cascade is not tame.
Show also that it has zero topological entropy.
\end{exer}

\begin{cor} \label{c:notTame1}
For the two-dimensional Lie group $G=\T^2\rtimes_B\Z$ with $B$ as
in the proof of Theorem~\ref{t:Lebed}, the conjugation action on $G_c$
is not Rosenthal representable.
\end{cor}
\begin{proof}
Restrict conjugation to $\Z$ acting on $\T^2$ and use
Theorem~\ref{t:Lebed} and Remark~\ref{r:semid}.
\end{proof}

More generally, for $\T^n\rtimes_A\Z$ the same conclusion holds
for every $A$ of infinite order by Remark~\ref{r:Lebed}.
For finite order the conjugation action is Hilbert representable
by \cite[Corollary~9.4]{Lupini-Aff}.

\sk
\begin{thm} \label{t:notTame}
There exists a metrizable profinite (compact zero-dimensional)
topological group $X$ and a topological group automorphism $a\colon X \to X$ such that the corresponding
action of the cyclic group $\Z$ on $X$ %
is not Rosenthal representable.
\end{thm}
\begin{proof}
Take $X=(\Z/2\Z)^\Z$ with the shift $a$. This is a metrizable
profinite group and $a$ is a continuous automorphism. The coordinate
functions are independent (Remark~\ref{r:BernNotTame}). Thus the
cascade is not tame.
\end{proof}

\begin{cor} \label{c:notTame2}
There exists a locally compact Polish non-archimedean
group $G$ such that the $G$-space $G_c$ is not Rosenthal representable.
\end{cor}
\begin{proof}
Take $G=X\rtimes_a\Z$ from Theorem~\ref{t:notTame}. It has a
compact open normal profinite subgroup $X$ and is locally compact,
Polish and non-archimedean. Restriction of conjugation to $\Z$
acting on $X$ gives the original cascade (Remark~\ref{r:semid}).
\end{proof}

Thus the group in Corollary~\ref{c:notTame2} is an extension of a
profinite group by a discrete group. In particular, it is elementary
in the sense of Wesolek~\cite{Wesolek}.

\begin{cor} \label{c:sym-conj}
For $G=S_\infty$, $U(\ell_2)$, $\Is(\mathbb U)$ or
$\Is(\mathbb U_1)$ the conjugation action on $G_c$ is not
Rosenthal representable.
\end{cor}
\begin{proof}
By Proposition~\ref{p:conj-constants} even the tame functions on
$G_c$ are constant.
\end{proof}

For comparison, let $G$ be second countable and either locally
compact or non-archimedean. For the left action in the first case
take normalized indicators $v_j$ of shrinking relatively compact open
identity neighborhoods in the left regular representation. In the
second case take $v_j=\delta_{U_j}$ in $\ell_2(G/U_j)$ for a base
of open subgroups $U_j$. In both cases the orbit map of
$(2^{-j}v_j)_{j\geq1}$ in the Hilbert sum is an embedding. Indeed,
outside any given identity neighborhood some fixed coordinate vector
is orthogonal to its translate, by disjointness of the supports.
The orbit lies on a sphere, where the weak and norm topologies agree.

\sk
\subsection{Banach representations of homogeneous actions}
\label{s:homog}

For a locally compact second countable group $G$ the left action on
$G$ is Hilbert representable. Even a compact homogeneous space $G/H$
can fail to be Rosenthal representable.

\begin{cor} \label{c:compact-cosets}
In each of the following cases $H=\{e\}\times\Z$ is discrete
and cocompact in $G$, and the compact $G$-space $G/H$ is not
Rosenthal representable.
\begin{enumerate}
\item \label{c:torus-coset}
$G=\T^2\rtimes_B\Z$ is the two-dimensional Lie group of
Corollary~\ref{c:notTame1}.
\item \label{c:profinite-coset}
$G=X\rtimes_a\Z$ is the elementary non-archimedean locally compact
group of Corollary~\ref{c:notTame2}.
\end{enumerate}
\end{cor}
\begin{proof}
By Proposition~\ref{p:A-H}, $(x,k)H\mapsto x$ identifies $G/H$
with $\T^2$ or $X$, respectively. Restriction to $H$ gives the
nontame cascade of Theorem~\ref{t:Lebed} or~\ref{t:notTame}.
\end{proof}

\begin{cor} \label{c:unipotent-coset}
Let $G=\SL_2(\R)$, $u=I+E_{12}$ and $H=C_G(u)$.
Then $G/H$ is Rosenthal representable and
\[
 \SUC(G/H)=\Asp(G/H)=\R\ch.
\]
In particular, $G/H$ is not Asplund representable.
\end{cor}
\begin{proof}
Here $H=\{\pm(I+tE_{12}):t\in\R\}$. The first column identifies
$G/H$ with $(\R^2\setminus\{0\})/\{\pm1\}$, since for first column
$v$ we may take $(-v_2,v_1)^T/\|v\|^2$ as second column.
The map $[v]\mapsto vv^T$ embeds this space in the symmetric matrices
(one recovers $v$ locally up to sign from any nonzero column).
The action $A\mapsto gAg^T$ is linear. Apply Theorem~\ref{t:LinAreTame}.

Since $H$ is noncompact, both equalities follow from
Lemma~\ref{l:SUC-stabilizer}. To see the obstruction in terms of
matrix coefficients, let $(h,\alpha)$ be a representation of $G/H$
on an Asplund space $V$ and put $\psi=\alpha(H)$. For every $v\in V$,
$m_{v,\psi}(g)=\langle v,g\psi\rangle$ belongs to
$\Asp(G)\subseteq\SUC(G)$ by Theorems~\ref{t:matrix}(6)
and~\ref{l:inclusions}(2). Since $u^j\in H$ fixes $\psi$,
$m_{v,\psi}(gu^j)=m_{v,\psi}(g)$. As $u^j=I+jE_{12}\to_s\infty$,
Veech's Theorem~\ref{t:veech} implies that every such coefficient
is constant. Thus $\alpha(gH)=g\psi=\psi$ for all $g\in G$.
\end{proof}

We recover Lupini's result~\cite[Corollary~4.4]{Lupini-Hom}
that $G/H$ is Rosenthal representable but not Asplund representable.
In~\cite[Corollary~4.3]{Me-AutComp} I proved that $G/H$ is not reflexively representable.

The matrix coefficient argument applies to every proper closed
noncompact subgroup of a group as in Corollary~\ref{c:SL_n}.
For such a group $G$ and a closed subgroup $H$, Lupini
\cite[Theorem~8.4]{Lupini-Hom} proved that $G/H$ is Asplund
representable iff $H$ is compact or $H=G$.

Recall the following question from \cite[Question~4.4]{Me-AutComp}.

	\begin{question} \label{q:RosCoset}\openquestionindex{q:RosCoset}{Rosenthal representability of homogeneous spaces}
Which interesting homogeneous $G$-spaces $G/H$ are Rosenthal representable?

In particular, for which closed subgroups $H$ of $\SL_n(\R)$ is $\SL_n(\R)/H$ Rosenthal representable?
\end{question}

For a real linear algebraic group and a real algebraic subgroup
the homogeneous space of their real points is Rosenthal representable
\cite[Theorem~5.1]{Lupini-Hom}. For $G=\SL_2(\R)$ Lupini
\cite[Theorem~7.1]{Lupini-Hom} gives the following criterion for a
closed subgroup $H$. The positive cases are precisely the nondiscrete
subgroups, the finite subgroups and the discrete subgroups with a
two-point limit set on the boundary of the hyperbolic plane.

\begin{prop} \label{p:SL-lattice-tame}
Let $G$ be a connected noncompact Lie group with simple Lie algebra
and finite center. For every lattice $\Gamma$ in $G$ we have
$\Tame(G/\Gamma)=\R\ch$. In particular, $G/\Gamma$ is not
Rosenthal representable. This applies to $\SL_n(\R)/\SL_n(\Z)$
for every $n\geq2$.
\end{prop}
\begin{proof}
Let $\mu$ be the invariant probability measure on $G/\Gamma$.
By transitivity it is ergodic and has full support.
For nonempty open sets $U,V$ we have
\[
 \mu(U\cap g^{-1}V)\longrightarrow\mu(U)\mu(V)>0
 \qquad(g\to\infty).
\]
Indeed, let $\pi$ be the Koopman representation on the real Hilbert
space $L^2_0(\mu)$ of functions of mean zero. Its matrix coefficients
belong to $\WAP(G)=C_0(G)+\R\ch$ by Theorem~\ref{t:matrix}(7)
and Corollary~\ref{c:SL_n}. Hence $\pi(g)$ has a weak operator
limit $P$ at infinity. For every $h\in G$ we have $\pi(h)P=P$
since $hg\to\infty$ as $g\to\infty$. Thus $P=0$ by ergodicity.
Apply this to the centered indicators of $U,V$.

For a nonconstant continuous real function $f$ on $G/\Gamma$
choose $a<b$ such that $U=\{f<a\}$ and $V=\{f>b\}$ are nonempty.
Having chosen $g_1,\ldots,g_k$, take $g_{k+1}$ so that both
$g_{k+1}^{-1}U$ and $g_{k+1}^{-1}V$ meet every previous intersection
$\bigcap_{i=1}^k g_i^{-1}W_i$, $W_i\in\{U,V\}$. This is possible
by the formula, since these finitely many sets are open and nonempty
by induction. Thus $(fg_i)$ is independent, which excludes tameness
by Theorem~\ref{t:tame-f}, since independence would persist on
any compact system inducing $f$.
\end{proof}

Lupini~\cite[Theorem~2.8]{Lupini-Hom} proved that $G/\Gamma$ is not
Rosenthal representable for any lattice $\Gamma$ in a connected
semisimple Lie group $G$ with finite center and at least one
noncompact simple factor. In the simple case we recover this result
by proving that every tame function on $G/\Gamma$ is constant.
For $G=\SL_2(\R)$ this includes the lattice case of his
classification~\cite[Theorem~7.1]{Lupini-Hom}.

For comparison, let $G=\SL_2(\R)$, $u=I+E_{12}$, $D=\langle u\rangle$
and $H=C_G(u)$. The discrete parabolic group $D$ has just one limit
point, $\infty$, since $u^nz=z+n$ in the upper half-plane.
Thus $G/D$ is not Rosenthal representable by the same classification.
Yet $\Tame(G/D)\ne\R\ch$. Indeed, tame functions on $G/H$ separate
points by Corollary~\ref{c:unipotent-coset}, and we can pull them
back under the natural map $G/D\to G/H$.

A compact homogeneous Asplund representable $G$-space is necessarily
equicontinuous by Corollary~\ref{c:RNisHNS} and
Proposition~\ref{p:minNS} (see also \cite[Theorem~6.10]{Me-FRepres03}).
For compact metrizable spaces the converse follows from
Theorem~\ref{t:GMU}. For example, the action of $\GL_d(\R)$ on
$\mathbb P^{d-1}(\R)$, $d\geq2$, is algebraically $2$-transitive
by extending independent pairs of representatives to bases. Hence
it is sensitive by Lemma~\ref{l:2tr-wm}.
It is tame by the work of Ellis~\cite{Ellis-93} (see
Remark~\ref{r:tri} and \cite[Example~5.7]{GM-TC}), hence Rosenthal
representable by Theorem~\ref{tame-eq}.

\sk
\section{Tame functions on \texorpdfstring{$c_0$}{c0}}
\label{s:c_0}

We follow \cite{Me-c_018}. Let $S$ denote the unit sphere of the
additive norm group $c_0$. Recall that for a topological group $G$
and $f\in\RUC(G)$ we have $f\in\Tame(G)$ iff the orbit $fG$ contains
no independent sequence (Definitions~\ref{d:ind} and~\ref{d:tameF},
\cite[Lemma~6.5(2),(3), arXiv version]{GM-MoreTame18}).
For a discrete group this criterion applies to every bounded real
function.

\begin{thm} \label{t:g1} \cite[Theorems~3 and~1]{Me-c_018} \
\begin{enumerate}
\item Let $f\colon c_0\to\R$ be bounded, not necessarily continuous.
If $f\leq a$ on $S$ and $f\geq b$ on $2S$ for some $a<b$, then $f$
is not tame even on the discrete group $c_0$.
\item The closures of the images of $S$ and $2S$ in the universal
tame compactification of the norm group $c_0$ intersect.
\end{enumerate}
\end{thm}
\begin{proof}
(1) Let $e_n$ be the $n$-th unit vector and put $f_n(x)=f(e_n+x)$.
Choose $a<a'<b'<b$. For disjoint finite $I,J\subseteq\N$ put
$v=\sum_{j\in J}e_j$, with $v=0$ if $J=\emptyset$.
Then $\|e_i+v\|=1$ for $i\in I$ and $\|e_j+v\|=2$ for $j\in J$.
Thus $f_i(v)<a'$ for $i\in I$ and $f_j(v)>b'$ for $j\in J$.
Hence $(f_n)$ is an independent sequence in the orbit of $f$.

(2) Otherwise a continuous function equal to $0$ and $1$ on the
two closures, respectively, would induce a tame function on $c_0$
separating $S$ and $2S$. Its orbit is unchanged on passing to the
discrete group, contradicting (1).
\end{proof}

The same conclusion holds for the universal Asplund compactification
since $\Asp(c_0)\subseteq\Tame(c_0)$ (Lemma~\ref{l:ourclasses}).

\begin{cor} \label{c:notTame}
The function $f\colon c_0\to[0,1)$, $f(x)=\frac{\|x\|}{1+\|x\|}$,
belongs to $\RUC(c_0)$ and is not tame even on the discrete copy
of $c_0$.
\end{cor}
\begin{proof}
The function $f$ is $1$-Lipschitz. Apply Theorem~\ref{t:g1}(1)
with $a=1/2$ and $b=2/3$.
\end{proof}

\begin{exer} \label{ex:radial-c0}
Let $f\colon c_0\to\R$ be bounded and radial, i.e.,
$f(x)=\varphi(\|x\|)$. Show that
\begin{enumerate}
\item on the discrete group $c_0$, $f$ is tame iff it is constant
on $c_0\setminus\{0\}$,
\item every continuous radial tame function on the norm group $c_0$
is constant.
\end{enumerate}
\end{exer}

By scaling, Theorem~\ref{t:g1} holds for $rS$ and $2rS$ for every
$r>0$. For the norm group $c_0$, Lupini proved that if $0<r<R$,
then every point of $rS$ belongs to the closure of $RS$ in the
topology induced by $\Tame(c_0)$ \cite[Corollary~7.6]{Lupini-Tame}.

In \cite[Question~1]{Me-c_018} I asked whether $\Tame(c_0)$ separates
points from closed sets and whether $c_0$ is Rosenthal representable
(cf.~\cite{GM-survey14,GM-MoreTame18}).
Lupini's results distinguish the two questions.

\begin{thm} \label{q:c0}
\textup{(Lupini \cite[Theorems~1.1 and~1.2]{Lupini-Tame})}
The additive Polish group $c_0$ is Asplund representable and hence
Rosenthal representable. Nevertheless, every neighborhood of zero
in the topology induced by $\Tame(c_0)$ meets $S$.
\end{thm}

Thus $c_0$ is Asplund representable \emph{as a topological group}.
It embeds into $\Is(V)$ with the strong operator topology for an
Asplund space $V$ (see the proof of Theorem~\ref{q:asp}).
Yet its \emph{left regular action} is not even Rosenthal representable,
since $\Tame(c_0)$ does not separate $0$ from $S$.

\sk
\subsection*{Gromov's compactification need not be a semigroup compactification}
\label{s:sc}

In \cite[Question~2]{Me-c_018} I asked which natural jointly continuous
$G$-compactifications of the left regular action of a topological group
$G$ are right topological semigroup compactifications. By
Theorem~\ref{p:RUC-comp} and Lemma~\ref{l:pu}, the criterion is left
m-introversion of the corresponding closed unital subalgebra of
$\RUC(G)$ invariant under left translations.

The compactifications corresponding to $\RUC(G)$, $\Tame(G)$,
$\Asp(G)$ and $\WAP(G)$ are semigroup compactifications
(Remark~\ref{r:intro} and Theorem~\ref{m-intro to intro}).
For a noncompact locally compact group the one-point compactification
is a semitopological semigroup compactification with the added point
as a zero (Exercise~\ref{exer:1p}).

For the Polish group $G=H(C)$ of homeomorphisms of the Cantor set
with the compact-open topology, the algebra
$\UC(G)=\RUC(G)\cap\LUC(G)$ is not left m-introverted
\cite[Theorem~13.4 and Remark~13.6, arXiv version]{GM-NewAlg08}
(see also Corollary~\ref{p:CUSUC}).

The Gromov compactification gives another example.
Let $G$ be a metrizable topological group. Choose a compatible
left-invariant metric $d$ on $G$ and put $\rho=d/(1+d)$.
By Theorem~\ref{t:Gr-comp}(1) the Gromov compactification
$\g\colon G\to P$ of $(G,\rho)$ is a proper $G$-compactification.
Its algebra is generated by the functions $\rho_z(x)=\rho(z,x)$,
$z\in G$ (Definition~\ref{d:GromCom}, see also \cite{Me-opit07,IbMe20}).

Put $f(x)=\rho(e,x)$. By left invariance,
\[
 (fg)(x)=\rho(e,gx)=\rho(g^{-1},x),\qquad
 \|fg-f\|_\infty=\rho(g,e).
\]
Thus $f\in\RUC(G)$ and the algebra of $\g$ is the closed unital
algebra $\mathcal A_f$ generated by $fG$. If $G$ is separable,
then so is $\mathcal A_f$, and hence $P$ is metrizable.

\begin{thm} \label{t:c0-Gromov}
For $d(x,y)=\|x-y\|$ the Gromov compactification
$\g\colon c_0\hookrightarrow P$ of $(c_0,d/(1+d))$ is metrizable
and is not a semigroup compactification.
\end{thm}

\begin{proof}
Since $c_0$ is separable, so is $\mathcal A_f$. If $\g$ were a
semigroup compactification, $\mathcal A_f$ would be m-introverted
by Fact~\ref{f:adm}(1). As $\mathcal A_f\subseteq\RUC(c_0)$,
Proposition~\ref{p:metrAlg}(2) and Lemma~\ref{l:ourclasses} would
give $f\in\Asp(c_0)\subseteq\Tame(c_0)$, contradicting
Corollary~\ref{c:notTame}.
\end{proof}

The following answers \cite[Question~3]{Me-c_018}.

\begin{prop} \label{p:c0-first-countable}
No proper right topological semigroup compactification of the
additive Polish group $c_0$ is first countable. In particular,
none is metrizable.
\end{prop}
\begin{proof}
A first countable target would be Fr\'echet--Urysohn, so by
Remark~\ref{r:smallSC} the algebra $\Tame(c_0)$ would determine
the topology, contrary to Theorem~\ref{q:c0}.
\end{proof}

In fact, Lupini~\cite[Corollary~11.3]{Lupini-Tame} proved that every
nonempty open subset of every proper semigroup compactification of $c_0$
contains a closed copy of $\beta\N$.

\section{Tame and Asplund functionals on Banach algebras}
\label{s:tame-functionals}

Tame functionals on Banach algebras were introduced in~\cite{Me-TF19},
where the corresponding definition for Asplund functionals was also indicated.
Both generalize the classical notion of a weakly almost periodic
functional.

\begin{defin}\label{d:tame-functional}
For a Banach algebra $A$ and $\lambda\in A^*$ consider the operator
\[
 L_\lambda\colon A\to A^*,\qquad L_\lambda(a)=\lambda\cdot a,\qquad
 (\lambda\cdot a)(b)=\lambda(ab).
\]
We say that $\lambda$ is \emph{weakly almost periodic},\index[t]{weakly almost periodic functional}
\emph{Asplund}\index[t]{Asplund functional} or \emph{tame}\index[t]{tame functional}
if $L_\lambda$ factors through a reflexive, Asplund or Rosenthal
Banach space, respectively. We use the right action on $A^*$.
\end{defin}

Equivalently, $\lambda\cdot B_A$ is a relatively weakly compact,
Asplund or tame subset of $A^*$, respectively
(see~\cite[Fact~2.32]{Kom-Arens26}). In the last two cases we are
testing fragmentability and eventual fragmentability, respectively,
of this family on the weak-star compact ball $B_{A^{**}}$
(Definition~\ref{d:AspSubsetInBan}). Thus
\[
 \WAP(A)\subseteq\Asp(A)\subseteq\Tame(A).
\]

Let $G$ be a discrete group. The multiplication in $\ell_1(G)$
recovers the translates of every $f\in\ell_\infty(G)$. Indeed,
consider the functional $\lambda_f(a)=\sum_{s\in G}a(s)f(s)$.
For the point masses $\delta_s,\delta_t$ we have
\[
\lambda_f(\delta_s*\delta_t)=f(st)=(fs)(t).
\]

For $A=\ell_1(G)$ the identity above gives
$\lambda_f\cdot\delta_s=\lambda_{fs}$. Since the point masses generate
$B_A$ as a closed absolutely convex set, the norm closure of
$\lambda_f\cdot B_A$ is the closed absolutely convex hull of $fG$
in $\ell_\infty(G)$. In~\cite[Theorem~3.2 and Question~3.6, arXiv version]{Me-TF19}
I proved that $\Tame(\ell_1(G))=\Tame(G)$ and asked whether the
equality extends to locally compact groups.

M.~Komisarchik~\cite[Theorem~6.3]{Kom-24} answered this question
affirmatively and obtained the Asplund analogue as well. In his notation
\[
 \Tame(L^1(G))=\Tame(G),\qquad \Asp(L^1(G))=\Asp(G).
\]
Here, as in~\cite{Kom-24}, on the left we consider only functionals
$\lambda_f(a)=\int_G a(s)f(s)\,ds$ with $f\in\RUC(G)$, where $ds$
is left Haar measure (cf.~\cite[Remark~2.31]{Kom-Arens26}).

Already for $A=\ell_1(\Z)$ both inclusions above are strict.
Indeed, $\xi_\N$ gives an Asplund functional which is not WAP,
while $n\mapsto\operatorname{sgn}\cos(2\pi n\a)$, $\a$ irrational,
gives a tame functional which is not Asplund
(Examples~\ref{e:tameNOThns}(1),(3)).

\sk
The two \emph{Arens products}\index[t]{Arens products} on $A^{**}$
extend multiplication on $A$ by taking weak-star limits in the two
possible orders. By the classical criterion
(see~\cite[Proposition~3.2]{Kom-Arens26}), $\lambda\in\WAP(A)$ iff
\[
 \langle\mu\square\nu,\lambda\rangle
 =\langle\mu\diamond\nu,\lambda\rangle\qquad(\mu,\nu\in A^{**}).
\]
I suggested to %
Komisarchik that he study tame
and Asplund functionals further, in particular their relation to
the Arens products. Since
$\langle\mu\square\nu,\lambda\rangle=\langle\mu,L_\lambda^*\nu\rangle$,
it is natural to look at the adjoint operator $L_\lambda^*$.
Komisarchik~\cite[Theorems~4.3 and~4.7]{Kom-Arens26}
gives the following criteria for $\lambda\in A^*$.
\ben
\item $\lambda$ is Asplund iff
$L_\lambda^*\colon (B_{A^{**}},w^*)\to(A^*,\|\cdot\|)$ is fragmented.
\item $\lambda$ is tame iff $L_\lambda^*(B_{A^{**}})$ is
\emph{co-tame},\index[t]{co-tame set} i.e., the evaluations by the
elements of $B_A$ form a tame family on this image.
\een

For a locally compact group $G$ with complete $\sigma$-finite Haar
measure, let $\mathcal G$ consist of the finitely additive
$\{0,1\}$-valued probabilities on Haar measurable sets vanishing on
null sets. By~\cite[Theorems~6.9 and~6.13]{Kom-Arens26},
$\varphi\in L^\infty(G)$ is right tame iff
$L_\varphi^*(\mathcal G)=\mathcal G\circledast\varphi$ is co-tame.
For $L^1(G)$ separable, $\varphi$ is right Asplund iff this set is norm separable.

\filbreak
\enlargethispage{\baselineskip}
\nt\textbf{An application to symbolic dynamics.}
For discrete $G$ and $D\subseteq G$ we have $\mathcal G=\beta G$ and
\[
 \mathcal G\circledast\chi_D=G_{\chi_D},\qquad
 (\omega\circledast\chi_D)(g)=1\ \Longleftrightarrow\ g^{-1}D\in\omega
\]
by~\cite[Lemma~6.8]{Kom-Arens26}. Since $G_{\chi_D}$ is norm discrete,
for countable $G$ the functional $\chi_D$ is right Asplund iff
$G_{\chi_D}$ is countable (cf.~Exercise~\ref{ex:HNS-subshifts}). For $G=\Z$ see our
results with E.~Glasner on tame and Asplund characteristic functions
\cite[Theorems~4.10 and~4.11, arXiv version]{GM-MoreTame18}
(cf.~\cite[Fact~6.12]{Kom-Arens26}).

\begin{question}[M.~Komisarchik]\label{q:Kom-tame}\openquestionindex{q:Kom-tame}{tame characteristic functions (Komisarchik, answered)}
\cite[Question~6.14]{Kom-Arens26}
Is there a useful tame analogue of the countability criterion
in~\cite[Proposition~6.10]{Kom-Arens26}?
\end{question}

Yes. For any discrete $G$, $\chi_D$ is right tame iff every infinite
$L\subseteq G$ contains an infinite $K$ with $\pi_K(G_{\chi_D})$
countable, by $\Tame(\ell_1(G))=\Tame(G)$ and
Proposition~\ref{p:coding-tame}(4).

Co-tameness of $G_{\chi_D}$ amounts to tameness of the coordinates,
since the evaluations by $B_{\ell_1(G)}$ contain them and lie in
their norm closed absolutely convex hull
(Theorem~\ref{f:sub-fr} and Lemma~\ref{l:convFr}(2)).

\filbreak
\section*{Notes to Chapter~\thechapter}

One motivation for my paper~\cite{Me-AutComp}, on which
\S\ref{s:automorphisms} is based, was to compare two natural actions
of a group on itself. For $S_\infty$ the left translations admit a
Hilbert representation, whereas for conjugation even the tame
functions are constant.

The Roelcke compactification of $\Is(\mathbb U_1)$ by bi-Kat{\accent20 e}tov
functions is due to V.V.~Uspenskij~\cite{Usp-sub}. For a common approach
to the three Roelcke compactifications used in
Theorem~\ref{t:conj-powers} see I.~Ben Yaacov and T.~Tsankov~\cite{BenTs}.
In our work with T.~Ibarluc\'ia~\cite[Theorems~3.5--3.7]{IbMe20}
on the greatest equivariant compactifications of the Urysohn spaces,
distances to a finite set of marked points play a central role.
For conjugation one has to follow the entire orbits of the marks.

In \cite[Theorem~3.10]{Me-AutComp} I proved Theorem~\ref{t:SL}(1)
for $n\geq3$ and (2) for $n\geq4$. The proof of (1) used weak mixing,
a consequence of the theorem of S.G.~Dani and S.~Raghavan on dense
orbits of frames~\cite[Theorem~3.4(i)]{DR}. In dimension two the
determinant of a pair prevents weak mixing, but the shear
argument on the annulus still works. For conjugation
M.~Lupini~\cite[Theorem~4.2]{Lupini-Hom} obtained the full range
$n\geq2$ for both $\SL_n(\R)$ and $\GL_n(\R)$.

W.A.~Veech's theorem~\cite{V} gives the short stabilizer argument
of Lemma~\ref{l:SUC-stabilizer}. Alternatively, apply the stabilizer
theorem of U.~Bader and T.~Gelander~\cite[Theorem~1.3]{BG17} to
the isometric action on the right translates of $g\mapsto f(gx)$
with the sup norm. This action is continuous since the function
belongs to $\UC(G)$, and its stabilizer contains $G_x$.
The matrix coefficients in Corollary~\ref{c:unipotent-coset} give
another application of Veech's theorem.

For projective actions see the work of R.~Ellis~\cite{Ellis-93}.
In our joint paper with E.~Glasner~\cite[Theorem~7.1 and Remark~7.4]{GM-TC}
we proved the tameness of finite-dimensional linear actions and
described the enveloping semigroup in terms of partial linear maps.
V.~Lebedev~\cite{Leb} characterized the tame affine cascades on tori.

In \cite[Theorem~3.17]{Me-AutComp} I used the free profinite group
of a nontame Cantor cascade. It is metrizable by our work with
M.~Shlossberg~\cite[Theorem~5.1]{MeSh-FrNA13}, and the generator
extends to an automorphism (Theorem~\ref{t:Stone-profinite}).
The resulting semidirect product with $\Z$ embeds into $S_\infty$
\cite[Theorem~5.1(3)]{MS1}. This gave the obstruction for conjugation
on $S_\infty$ in \cite[Corollary~3.19]{Me-AutComp}. It passes to
$U(\ell_2)$ by permutation matrices and to both Urysohn isometry
groups by universality (see \cite{Usp-Ury90},
\cite[Proposition~2.10]{Lupini-Hom} and \cite[Proposition~9.5]{Lupini-Aff}).

Recently M.~Lupini~\cite{Lupini-Aff,Lupini-Hom} answered several questions
from~\cite{Me-AutComp} on affine actions, conjugation and homogeneous
spaces. His proof for lattices~\cite[Theorem~2.8]{Lupini-Hom} uses
entropy and applies to connected semisimple Lie groups with finite
center and at least one noncompact simple factor. In
Proposition~\ref{p:SL-lattice-tame} we use matrix coefficients to
obtain mixing and then construct an independent sequence of
translates of each nonconstant continuous real function.

In \cite{Me-c_018} I asked whether tame functions determine the norm
topology of $c_0$. Earlier, S.~Ferri and J.~Galindo~\cite{FGwap} had
proved that $c_0$ is not reflexively representable. M.~Lupini~\cite{Lupini-Tame}
combined a stabilization theorem of W.T.~Gowers~\cite{Gowers92} with
the independent translates of Theorem~\ref{t:g1}(1) to give a negative
answer. At the same time he constructed an Asplund representation of
the group $c_0$. Thus the distinction between representing a group
and representing its left action arises already for the additive
group of a classical separable Banach space.

\chapter{Exercises (Hints and solutions)}

\medskip
\centerline{\textbf{Chapter~\ref{ch:actions}}}
\nopagebreak\smallskip
\nt\textbf{Exercise~\ref{l:u-products}.}\par\nopagebreak
\begin{proof}
	Let $\{\eps_n:n\in\N\}$ be a countable entourage base of $X$, and let $p_j$ denote the $j$-th projection restricted to $X$. For each $n$ there are a finite set $J_n\subset I$ and entourages $V_{n,j}$ in the factors, $j\in J_n$, such that
	$$\bigcap_{j\in J_n}(p_j\times p_j)^{-1}(V_{n,j})\subseteq\eps_n.$$
	Thus the projection onto the countable set $J=\bigcup_n J_n$ induces the original uniformity on $X$. Since $X$ is separated, this projection is injective and hence a uniform embedding.
\end{proof}

\sk
\nt\textbf{Exercise~\ref{exer:p-top1}.}\par\nopagebreak
\begin{proof}
(1) Fix $h\in X^X$. We show that $r_h\colon X^X\to X^X$, $f\mapsto fh$, is continuous.

\emph{First proof (nets).} Let $f_i\to f$ pointwise. %
For every $x\in X$ we have $f_i(h(x))\to f(h(x))$.
Thus $f_ih\to fh$ pointwise. %

\emph{Second proof (subbases).} We recall the following fact.

\nt\textbf{Fact.} \label{sub}
\emph{A map is continuous if the inverse image of each member of
a subbase of the target is open.\footnote{A family $\g$ of open sets is
a \emph{subbase} if its finite intersections form a base.}}

By Definition~\ref{d:p} the sets $(x;U):=\{f\in X^X:f(x)\in U\}$,
where $x\in X$ and $U$ is open in $X$, form a subbase for the
pointwise topology. Now $r_h^{-1}((x;U))=(h(x);U)$.

\smallskip
(2) Let $h\in C(X,X)$. We show that the left translation
$l_h\colon X^X\to X^X$, $f\mapsto hf$, is continuous.

\emph{First proof.} If $f_i\to f$ pointwise, then by continuity of $h$
we have $h(f_i(x))\to h(f(x))$ for every $x\in X$.
Thus $h\circ f_i\to h\circ f$ pointwise. %

\emph{Second proof.} For each subbasic open set $(x;U)$,
$l_h^{-1}((x;U))=(x;h^{-1}(U))$ is open.

Thus $C(X,X)$ is a semitopological subsemigroup of $X^X$.

\smallskip
\nt\textbf{Remark.} On $C([0,1],[0,1])$ with the pointwise topology,
composition is nowhere jointly continuous.
Fix $(h_0,f_0)$ and a proper open neighborhood $O$ of $h_0(f_0(1))$
in $[0,1]$. Let basic neighborhoods of $h_0$ and $f_0$ be given,
restricting their values on finite sets $F$ and $E$, respectively.
Choose $z\in[0,1]\setminus F$ sufficiently close to $f_0(1)$ to meet
any restriction at $1$. By piecewise linear interpolation choose $f$
agreeing with $f_0$ on $E\setminus\{1\}$ with $f(1)=z$, and $h$
agreeing with $h_0$ on $F$ with $h(z)\notin O$. Then $h,f$ belong
to the prescribed neighborhoods, but $h\circ f\notin(1;O)$.

\smallskip
(3) By (2), $C(X,X)\subseteq\Lambda(X^X)$. Conversely, suppose
that $l_h$ is continuous. We may assume $X\ne\emptyset$.
Fix $a\in X$ and let $c_y$ be the constant map with value $y$.
The map $c\colon X\to X^X$, $y\mapsto c_y$, is continuous since
each coordinate is the identity. Hence
$h=\operatorname{ev}_a\circ l_h\circ c$ is continuous.
Thus $\Lambda(X^X)=C(X,X)$.

If $X^X$ is semitopological, every selfmap of $X$ is continuous.
Suppose $X$ is $T_1$. The case $|X|\leq 1$ is clear.
Fix distinct $a,b\in X$. For each $A\subseteq X$ the map equal
to $a$ on $A$ and to $b$ elsewhere is continuous. Thus $A$ is closed,
being the inverse image of $\{a\}$. Hence $X$ is discrete.

Conversely, if $X$ is discrete, agreement on a finite set defines
a basic neighborhood in $X^X$. To fix $f\circ g$ on a finite set $F$,
it suffices to fix $g$ on $F$ and $f$ on $g(F)$. Hence composition
is jointly continuous.
\end{proof}

\sk
\nt\textbf{Example~\ref{exer:Theta(d)}.}\par\nopagebreak

\begin{proof}
(a) The identity and compositions are contractive.
Let $s_i\to s$ and $t_i\to t$ pointwise in $\Theta(M,d)$.
For each $x\in M$ contractivity of $s_i$ gives %
\[
 d(s_it_ix,stx)\leq d(t_ix,tx)+d(s_i(tx),s(tx))\to0.
\]
Hence $s_it_i\to st$ pointwise.

\smallskip
(b) Multiplication on $\Is(M)$ is continuous by (a).
If $s_i\to s$ in $\Is(M)$, then for every $x\in M$,
$d(s_i^{-1}x,s^{-1}x)=d(x,s_i(s^{-1}x))\to0$.
Thus inversion is continuous.

\smallskip
(c) If $s_i\to s$ pointwise and $x_i\to x$, then
$d(s_ix_i,sx)\leq d(x_i,x)+d(s_ix,sx)\to0$.
\end{proof}

\sk
\begin{samepage}
\nt\textbf{Exercise~\ref{r:simple}.}\par\nopagebreak
\begin{proof}
(i) $\Rightarrow$ (ii) $\Rightarrow$ (iii) is immediate, taking $Y=X$.

\smallskip
(iii) $\Rightarrow$ (iv). Let $Y$ be as in (iii). Fix $x\in X$ and $s_0\in S$.
For every $y\in Y$ contractivity gives
\[
 d(sx,s_0x)\leq d(sx,sy)+d(sy,s_0y)+d(s_0y,s_0x)
 \leq 2d(x,y)+d(sy,s_0y).
\]
Given $\eps>0$, choose $y\in Y$ with $d(x,y)<\eps/3$.
By (iii), $d(sy,s_0y)<\eps/3$ for $s$ in a neighborhood of $s_0$.
Thus $s\mapsto sx$ is continuous for each $x\in X$, so
$h\colon S\to\Theta(X,d)$ is continuous in the pointwise topology.

\smallskip
(iv) $\Rightarrow$ (i). Compose $h\times\mathrm{id}_X$ with
the continuous evaluation map of Example~\ref{exer:Theta(d)}(c).
\end{proof}
\end{samepage}

\sk
\nt\textbf{Exercise~\ref{e:co}.}\par\nopagebreak
\begin{proof}
(3) Suppose $s(y)\in O$, where $s\in C(Y,Y)$ and $O$ is open in $Y$.
Choose an open neighborhood $U$ of $y$ with $\overline U\subseteq s^{-1}(O)$.
Then $[\overline U,O]\times U$ is a neighborhood of $(s,y)$
mapped into $O$ by evaluation. Restrict to $S\times Y$.
The action law follows from composition. If $S$ has an identity,
it acts identically on $Y$ iff it is $\mathrm{id}_Y$.

\smallskip
(4) More generally, let $F\colon T\times Y\to Y$ be continuous.
Then $t\mapsto F(t,\cdot)$ is continuous into $C_c(Y,Y)$.
Indeed, suppose $F(\{t_0\}\times A)\subseteq O$ with $A$ compact and $O$ open.
For each $y\in A$ choose open neighborhoods $W_y$ of $t_0$ and
$U_y$ of $y$ with $F(W_y\times U_y)\subseteq O$. Take a finite
subcover of $A$ by the $U_y$ and intersect the corresponding $W_y$.
The resulting neighborhood $W$ satisfies $F(W\times A)\subseteq O$.
Applying this to evaluation for $T=(S,\tau_0)$ we obtain the
continuity of the inclusion $(S,\tau_0)\to C_c(Y,Y)$, as desired.

\smallskip
(1) By (3) the map $((s,t),y)\mapsto s(t(y))$ is continuous.
Now (4) with $T=C_c(Y,Y)\times C_c(Y,Y)$ gives continuity of
composition. The identity is $\mathrm{id}_Y$.

\smallskip
(2) The continuous point evaluations separate the maps, so $C_c(Y,Y)$
is Hausdorff. Multiplication on $H(Y)$ is continuous by (1).
For $A$ compact, $O$ open and $h\in H(Y)$ we have
$h^{-1}(A)\subseteq O$ iff $h(Y\setminus O)\subseteq Y\setminus A$.
Since $Y\setminus O$ is compact and $Y\setminus A$ is open,
inversion is continuous.
\end{proof}

\sk
\nt\textbf{Exercise~\ref{exer-Theta-w}.}\par\nopagebreak
\begin{proof}
(1) Apply Example~\ref{exer:Theta(d)}(a),(b) to the norm metric
and restrict to linear maps. On $\Is(V)$ we have
$\|sv-tv\|=\|v-s^{-1}tv\|$. Thus the conditions
$\|sv-tv\|<\eps$ for $v$ in a finite subset of $V$ give precisely
the basic entourages of $\mathcal U_L$.

\smallskip
(2) If $s_i\to s$ in $L(V)_w$ and $t\in L(V)$, then for every
$v\in V$ and $f\in V^*$,
$f(s_itv)\to f(stv)$ and $(ft)(s_iv)\to(ft)(sv)$,
since $tv\in V$ and $ft\in V^*$. Thus both translations are continuous.
Restrict to the submonoid $\Theta(V)$.

\smallskip
(3) On $\ell_2$ put $A_nx=\langle x,e_n\rangle e_1$ and
$B_nx=\langle x,e_1\rangle e_n$, where $(e_n)$ is the standard
orthonormal basis. Both are contractions and both converge to $0$
in WOT since $e_n\to0$ weakly. But $A_nB_ne_1=e_1$ for every $n$,
so multiplication is discontinuous at $(0,0)$.

\smallskip
(4) Since $s$ and $s^*$ are contractions, they preserve the respective
unit balls. The formula $s^*f=fs$ defines a left action of the
opposite monoid. For fixed $s$ the maps $v\mapsto sv$ and $f\mapsto fs$
are weakly and weak-star continuous, respectively. For fixed $v,f$
the function $s\mapsto f(sv)=(fs)(v)$ is WOT-continuous.
This proves separate continuity on both balls.

Neither action need be jointly continuous. Indeed, in (3) identify
$\ell_2$ with its dual. Then $A_n,B_n\to0$ in WOT and $e_n\to0$
weakly, whereas $A_ne_n=B_n^*e_n=e_1$ for every $n$.

\smallskip
(5) Apply Lemma~\ref{l:opp}. Indeed, if $s_i\to s$ strongly and
$f_i\to f$ weak-star in $B(V^*)$, then for every $v\in V$,
\[
 |(f_is_i-fs)(v)|\leq\|s_iv-sv\|+|(f_i-f)(sv)|\to0.\qedhere
\]
\end{proof}

\sk
\begin{samepage}
\nt\textbf{Exercise~\ref{exer:1p}.}\par\nopagebreak
\begin{proof}
Adjoining a zero $\infty$ preserves associativity.
Both translations by $\infty$ are constant. For $a\in G$ the left
and right translations are homeomorphisms of $G$ and extend
continuously to $S$ by fixing $\infty$. Indeed, for every compact
$K\subseteq G$ the sets $a^{-1}K$ and $Ka^{-1}$ are compact.
Thus $S$ is semitopological.

We give two proofs that multiplication $m\colon S\times S\to S$
is discontinuous at $(\infty,\infty)$.

\emph{First proof.} %
Take the neighborhood $S\setminus\{e\}$ of $\infty$.
Given neighborhoods $U,V$ of $\infty$, choose a compact symmetric
set $K\subseteq G$ with $S\setminus K\subseteq U\cap V$, replacing $K$
by $K\cup K^{-1}$ if necessary. Since $G$ is noncompact, choose
$x\in G\setminus K$. Then $x^{-1}\in G\setminus K$, so $e=xx^{-1}\in UV$.

\emph{Second proof.} %
Put $A=m^{-1}(\{e\})=\{(x,x^{-1}):x\in G\}$.
It is not closed in the compact space $S\times S$, since otherwise
its first projection $G$ would be compact. In $G\times S$ it is closed
as the graph of inversion, and by symmetry it is closed in $S\times G$.
Thus $(\infty,\infty)\in\overline A\setminus A$.
Since $\{e\}$ is closed, $m$ is discontinuous at this point.
\end{proof}
\end{samepage}

\sk
\nt\textbf{Exercise~\ref{exer:GintoCompSem}.}\par\nopagebreak
\begin{proof}
Put $K=\overline G$ and let $e$ be the identity of $G$.
By continuity of multiplication $K$ is a subsemigroup and $ex=xe=x$ for $x\in K$.
For $x\in K$ choose a net $g_i\to x$ in $G$.
Passing to a subnet we may assume that $g_i^{-1}\to y\in K$.
Then $xy=yx=e$ by joint continuity. Thus $K$ is a group.
The graph $\{(x,y)\in K^2:xy=e\}$ of inversion is closed in $K^2$,
hence compact. Its first projection onto $K$ is a continuous bijection,
hence a homeomorphism. Thus inversion is continuous.
\end{proof}

\sk
\nt\textbf{Exercise~\ref{ex:lc-subgroup}.}\par\nopagebreak
\begin{proof}
Let $H$ be a locally compact subgroup of a Hausdorff topological group $G$.
Choose a compact neighborhood $K$ of $e$ in $H$ and an open neighborhood
$U$ of $e$ in $\overline H$ with $U\cap H\subseteq K$.
By density, $U\subseteq\overline{U\cap H}\subseteq K$, since $K$ is closed in $G$.
Thus $H$ is open in $\overline H$. Its other cosets are open as well,
so $H$ is closed in $\overline H$ and $H=\overline H$.
\end{proof}

\sk
\nt\textbf{Exercise~\ref{ex:Ellis-Numakura}.}\par\nopagebreak
\begin{proof}
Every decreasing chain of nonempty compact subsemigroups has nonempty
intersection by compactness. The intersection is again a compact subsemigroup.
By Zorn's lemma choose a minimal nonempty compact subsemigroup $K$.
Fix $a\in K$. Then $Ka$ is compact by right continuity and is a subsemigroup,
since $(xa)(ya)=(xay)a$ for $x,y\in K$. Hence $Ka=K$.
It follows that $L=\{x\in K:xa=a\}$ is nonempty.
Again by right continuity $L$ is closed, and $x,y\in L$ imply $(xy)a=xa=a$.
Thus $L=K$. In particular $a^2=a$.
\end{proof}

\sk
\nt\textbf{Exercise~\ref{ex:circle-infinity}.}\par\nopagebreak
\begin{proof}
(1) Since $\Z\a$ is dense in $\T$, deleting finitely many terms of
$(n\a)_{n\in\Z}$ leaves a dense set. Hence every $p_t$ belongs to $K$.
Over each isolated point $n\in\Z_\infty$ the only point of $K$ is $j(n)$.
The formulas
\[
j(n)p_t=p_tj(n)=p_{n\a+t},\qquad p_sp_t=p_{s+t}
\]
show that $K$ is a submonoid of the compact metrizable semitopological
monoid $\Z_\infty\times\T$ and that the remainder is an ideal isomorphic
to $\T$ as a topological group. The two idempotents are $j(0)$ and $p_0$.

\smallskip
(2) If either factor is isolated, separate continuity gives joint continuity.
At $(p_s,p_t)$ multiplication is discontinuous iff $s+t\in\Z\a$.
Indeed, if $s+t=m\a$, choose $|n_k|\to\infty$ with $n_k\a\to s$.
Then $j(n_k)\to p_s$ and $j(m-n_k)\to p_t$, while
$j(n_k)j(m-n_k)=j(m)$ for every $k$.

Conversely, let $x_k\to p_s$ and $y_k\to p_t$. The second coordinate
of $x_ky_k$ tends to $s+t$. If $x_ky_k$ fails to converge to $p_{s+t}$,
its first coordinate lies in a fixed finite subset of $\Z$ infinitely
often. Passing to a subsequence we have $x_ky_k=j(m)$ for some fixed
$m$, whence $s+t=m\a$. For each $s$ the set $\Z\a-s$ is dense in $\T$,
as required.

\smallskip
(3) For finitely supported $x,y\in\ell_2(\Z)$ we have
$\lan U^nx,y\ran=0$ for all sufficiently large $|n|$.
By density and $\|U^n\|=1$ we get $U^n\to0$ in WOT as $|n|\to\infty$.
Thus $n\mapsto U^n$ extends to a continuous homomorphism on $\Z_\infty$
by sending $\infty$ to the zero operator. Taking the direct sum with
$t\mapsto R_t$ gives a continuous homomorphism on $K$ sending $j(n)$
to $T^n$ and $p_t$ to $0\oplus R_t$. It is injective, since the powers
of $U$ are distinct and $t\mapsto R_t$ is injective. By compactness
it is a homeomorphism onto its image, which is the weak operator closure
of $\{T^n:n\in\Z\}$ by density of $j(\Z)$ in $K$.
\end{proof}

\sk
\medskip
\centerline{\textbf{Chapter~\ref{ch:equi-repr}}}
\nopagebreak\smallskip
\nt\textbf{Exercise~\ref{ex:cyclic-Hilbert-sphere}.}\par\nopagebreak
\begin{proof}
For either choice of $X$ we have
$\|fg-f\|_\infty\leq\|g^{-1}v-v\|=\|v-gv\|$, so $f\in\RUC(X)$.
The continuous map
\[
 (B_H,w)\longrightarrow [-1,1]^G,\qquad
 u\longmapsto \big(\lan u,g^{-1}v\ran\big)_{g\in G}
\]
is injective since $Gv=\s_H$. By weak compactness it is an embedding.
Its restriction to $X$ is $f_\sharp$.

The sphere is weakly dense in $B_H$. Indeed, given $u\in B_H$
and finitely many test vectors, add to $u$ a vector of norm
$\sqrt{1-\|u\|^2}$ orthogonal to $u$ and to all the test vectors.
Thus the image of the ball is $X_f$ in both cases.
On the sphere the weak and norm topologies coincide, since
$\|x-y\|^2=2-2\lan x,y\ran$ for unit vectors.
On the ball an orthonormal sequence converges weakly to zero but stays at
distance one from zero. Hence only the first compactification is proper.
\end{proof}

\sk
\nt\textbf{Exercise~\ref{e:easy}.}\par\nopagebreak
\begin{proof}
(1) Given $\eps\in\U$, choose a symmetric $D\in\U$ with $D^2\subseteq\eps$.
For $s$ near $s_0$, boundedness gives $(sx,s_0x)\in D$ for all $x$.
For $x$ near $x_0$, saturation gives $(s_0x,s_0x_0)\in D$.
Hence $(sx,s_0x_0)\in\eps$.

(2) Write $\widetilde U$ as in Example~\ref{e:gr-unif}.
Left translation by $g$ takes $\widetilde{g^{-1}Ug}$ into $\widetilde U$,
giving saturation. If $g\in Ug_0$, then $(gxH,g_0xH)\in\widetilde U$
for every $x\in G$, giving boundedness (take $U$ symmetric).
For closed $H$ the quotient $G/H$ is Hausdorff, so $\U_R$ is separated.

(3) Each translation is uniform by compactness.
Given $\eps\in\U$, take an open entourage $D\subseteq\eps$.
The open set $\{(s,x):(s_0x,sx)\in D\}$ contains $\{s_0\}\times X$.
By compactness it contains $V\times X$ for some neighborhood $V$ of $s_0$.

(4) Put $[\eps]=\{(s,t)\in S^2:(sx,tx)\in\eps\ \forall x\in X\}$.
These sets form a base of $\xi$. The homomorphism for evaluation on $X$
is the inclusion, hence uniform. Each left translation $t\mapsto st$ on $S$
is uniform since $s\colon X\to X$ is uniform. Moreover,
$(s,t)\in[\eps]$ implies $(su,tu)\in[\eps]$ for every $u\in S$.
Thus $s\mapsto\lambda_s$ is uniform for uniform convergence on $S$.

(5) Given $\eps\in\xi$, right invariance gives $\dl\in\xi$ such that
$(s,t)\in\dl$ implies $(sx,tx)\in\eps$ for all $x\in S$.
Thus $s\mapsto\lambda_s$ is uniform, and each $\lambda_s$ is uniform by hypothesis.

(6) Choose a uniform star-refinement $R$ of $P$. By saturation there is
a uniform cover $Q$ such that $s_0Q\succ R$. By boundedness choose a
neighborhood $V$ of $s_0$ such that $s_0x,sx$ lie in a common member
of $R$ for every $x\in X$ and $s\in V$. For $A\in Q$ take $C\in R$
with $s_0A\subseteq C$. Then $VA$ lies in the star of $C$ in $R$,
hence in a member of $P$.

Conversely, $s_0Q\succ P$ gives uniform continuity of the $s_0$-translation.
Given $\eps\in\U$, choose $P$ with $\bigcup_{B\in P}B\times B\subseteq\eps$.
For $x\in A\in Q$ and $s\in V$, both $s_0x$ and $sx$ belong to $VA$,
hence $(s_0x,sx)\in\eps$.
\end{proof}

\sk
\nt\textbf{Exercise~\ref{ex:dense-proper-translations}.}\par\nopagebreak
\begin{proof}
	Fix a compatible right-invariant metric $d$ on $X$. Since $X$ is nonprecompact and
	$G$ is dense, there are $\eta>0$ and an $\eta$-separated sequence $(a_n)$ in $G$.
	The proper dense subgroup $G$ has empty interior. Choose $x_n\in X\setminus G$
	with $d(x_n,e)<\min\{\eta/4,1/n\}$. Put $A=\{a_n:n\ge1\}$ and $B=\{x_na_n:n\ge1\}$.
	Right invariance gives $d(x_na_n,a_n)<\eta/4$, so both sets are uniformly separated
	and hence closed. They are $\pi$-disjoint since $GA\subseteq G$ and $B\cap G=\emptyset$.
	For each $V\in N_e(G)$, density of $G$ implies that $cl_X(V)$ contains a nbd of $e$ in $X$.
	Thus $x_n\in cl_X(V)$ eventually, giving $x_na_n\in cl_X(VA)\cap B$.
	By Lemma~\ref{lem2}, $X$ is not $G$-normal.
\end{proof}

\sk
\medskip
\centerline{\textbf{Chapter~\ref{s:fun}}}
\nopagebreak\smallskip
\nt\textbf{Exercise~\ref{ex:doubled-fan}.}\par\nopagebreak
\begin{proof}
	Let $q\colon D\to K$ be the indicated map and $o$ the common point.
	Each pair of corresponding spines, already joined at the tip, now forms a circle.
	Map the $n$th circle homeomorphically onto the plane circle with center
	$(1/n,0)$ and radius $1/n$, taking $o$ to the origin. The prescribed
	neighborhoods at $o$ give precisely the subspace topology of this compact
	union, the Hawaiian earring.

	The map $q$ is continuous on each of the two closed fans. Indeed, at the base
	only finitely many spines require a restriction on the radius of a ball.
	The induced action is continuous on each circle by pasting the two closed arcs.
	At $o$ use also the invariance of every circle, since a neighborhood of $o$
	contains all but finitely many circles. Thus $q$ is a $G$-compactification.

	By Theorem~\ref{t:notGTych} each $f\in\RUC_G(D)$ takes the same value at
	the two bases. The estimate in its proof, applied to each fan, gives
	oscillation tending to zero on the circles. Hence the induced function
	is continuous at $o$, and elsewhere continuity is clear.
	Apply Corollary~\ref{Gelf}.
\end{proof}

\sk
\nt\textbf{Exercise~\ref{e:K-A}.}\par\nopagebreak
\begin{proof}
	By joint continuity and compactness of $K$ there is $V\in N_e(G)$ with
	$VK\subseteq X\setminus A$. Choose $U\in N_e(G)$ with $U^{-1}U\subseteq V$.
	Then $U^{-1}UK\cap A=\emptyset$, as required. For the monoid in Example~\ref{ex:BH}
	take $K=\{1\}$ and $A=\N\setminus\{1\}$. Every identity neighborhood contains a map
	sending some $n\in A$ to $1$, and hence $1\in UK\cap UA$ for every such $U$.
\end{proof}

\sk
\nt\textbf{Exercise~\ref{e:G/H}.}\par\nopagebreak
\begin{proof}
The entourages $E_U=\{(x,ux):x\in G/H,\ u\in U\}$, $U\in N_e(G)$, form a base of $\U_r$.
They give boundedness, and $(g\times g)E_U=E_{gUg^{-1}}$ gives uniform continuity of each translation.
Conversely, by boundedness every entourage of an equiuniformity contains some $E_U$.
\end{proof}

\sk
\nt\textbf{Exercise~\ref{ex:roelcke-greatest}.}\par\nopagebreak
\begin{proof}
	The continuous open map $(s,t)\mapsto st^{-1}$ identifies
	$(G\times G)/\Delta_G$ with $G$ as a $(G\times G)$-space.
	For symmetric $U\in N_e(G)$ the corresponding basic balls of the right
	uniformity of the coset space are $UxU$. These are precisely the
	Roelcke balls. Apply Theorem~\ref{t:G/H}.

	For $G=\R$ conjugation is trivial, so $\beta_G(G_c)=\beta\R$, whereas
	$\rho(G)$ is the Samuel compactification for the usual metric.
	The bounded continuous function $\sin(x^2)$ is not uniformly continuous,
	as is seen at $\sqrt{2\pi n}$ and $\sqrt{2\pi n+\pi/2}$.
	It therefore does not extend to $\rho(G)$. The canonical surjection
	$\beta_G(G_c)\to\rho(G)$ cannot be one-to-one.
\end{proof}

\sk
\begin{samepage}
\nt\textbf{Exercise~\ref{ex:gromov-metrizable}.}\par\nopagebreak
\begin{proof}
	For bounded $d$ and a countable dense subset $A$ of $X$, the functions
	$d(a,\cdot)$, $a\in A$, generate $\U_{w,d}$, since
	$|d(x,z)-d(a,z)|\le d(x,a)$. Thus $\g X$ is the closure of the image
	of $X$ in the countable product $[0,\operatorname{diam} X]^A$.

	Conversely, if $\g X$ is metrizable, its subspace $X$ is separable.
	If $d$ is unbounded, fix $o\in X$ and choose $x_n$ with
	$r_n=d(o,x_n)$ and $r_{n+1}>r_n+1$. Every bounded real sequence
	$(a_n)$ has the form $a_n=h(r_n)$ for a bounded Lipschitz function
	$h$ on $[0,\infty)$, by linear interpolation and constant extension
	to $[0,r_1]$. Then $h(d(o,\cdot))$ is $\U_{w,d}$-uniform and extends
	to $\g X$. Hence the closure of the discrete set $\{x_n:n\in\N\}$
	in $\g X$ is homeomorphic to $\beta\N$, which is nonmetrizable.
\end{proof}
\end{samepage}

\sk
\nt\textbf{Exercise~\ref{ex:fixed-Cantor}.}\par\nopagebreak
\begin{proof}
	(1) Let $(U_n)$ be a countable local base of open subgroups at $e$.
	Take for $\Omega$ the disjoint sum of countably many copies of each
	$G/U_n$. Each quotient is countable, so $2^\Omega$ is a Cantor set.
	As in Subsection~\ref{s:na-Cantor}, the action
	$(hy)(\omega)=y(h^{-1}\omega)$ realizes $G$ as a topological subgroup
	of $H(2^\Omega)$.

	Given $X$, choose a countable separating family of clopen sets $A_k$.
	Each setwise stabilizer is open by Lemma~\ref{l:stone-homeo}, so it
	contains some $U_{n(k)}$. On a fresh copy of $G/U_{n(k)}$ put
	\[
	\alpha(x)(gU_{n(k)})=\mathbf{1}_{A_k}(g^{-1}x)
	\]
	and put zero on the unused copies. The stabilizer condition makes
	these coordinates well defined. They are continuous, and
	$\alpha(hx)(gU_{n(k)})=\alpha(x)(h^{-1}gU_{n(k)})$.
	The identity cosets separate points of $X$, so compactness gives
	an equivariant embedding.

	(2) Embedding the one-point system forces a fixed point. For
	$G=\Z/2\Z$ an equivariant retraction onto the free two-point system
	would have to send it to a fixed point of that system.
\end{proof}

\sk
\medskip
\centerline{\textbf{Chapter~\ref{ch:factor-approx}}}
\nopagebreak\smallskip

\sk
\nt\textbf{Exercise~\ref{ex:G-map}.}\par\nopagebreak
\begin{proof}
	For each fixed $s$ the maps $z\mapsto f_2(sz)$ and $z\mapsto sf_2(z)$ are continuous and agree on $f_1(X)$. Since $Y$ is Hausdorff, their equalizer is closed and hence equals $Z$. Only continuity of the individual translations is used.
\end{proof}

\sk
\nt\textbf{Exercise~\ref{exer:essent-J}.}\par\nopagebreak
\begin{proof}
	(1) A compatible saturated metric for the Polish group $G$ would make the fan $G$-Tychonoff by Theorem~\ref{t:myBaire}, contrary to Theorem~\ref{t:notGTych}.
	(2) For any bounded compatible metric $d$ the countable family $d_h(x,y)=d(hx,hy)$, $h\in H$, generates a compatible metrizable uniformity. The $H$-translations permute its generating pseudometrics, so it is saturated.
	If a compatible metric uniformity were quasibounded for $H$, take a closed entourage $\eps$. There would be an open $U\in N_e(G)$ and an entourage $\delta$ such that $(hx,hy)\in\eps$ for $h\in H\cap U$ and $(x,y)\in\delta$. For each such pair, density and orbit continuity give $(gx,gy)\in\eps$ for all $g\in U$. Closed entourages form a base, so the uniformity would be quasibounded for $G$, contradicting Theorems~\ref{t:Tyc} and~\ref{t:notGTych}.
\end{proof}

\sk
\nt\textbf{Exercise~\ref{ex:finite-limit}.}\par\nopagebreak
\begin{proof}
	Compatible finite strings give all of $2^\N$. The projections
	and the bonding maps are equivariant for translation through the
	respective finite quotients. The image consists of the sequences
	of finite support. It meets every basic cylinder and misses, for
	instance, the constant sequence of ones. In Lemma~\ref{l:Kulpa-inverse}
	the image of a complete $X$ is complete for the induced uniformity,
	hence closed in the Hausdorff inverse limit. Being dense, it is
	the whole limit.
\end{proof}

\begin{samepage}
\sk
\nt\textbf{Exercise~\ref{ex:cyclic-dim}.}\par\nopagebreak
\begin{proof}
	For $n=0$ use the $p$-adic topology, whose completion is the
	zero-dimensional compact group of $p$-adic integers. For $0<n<\infty$
	choose $1,\alpha_1,\ldots,\alpha_n$ linearly independent over $\Q$.
	Give $\Z$ the topology induced by the embedding
	\[
	k\longmapsto(k\alpha_j\bmod 1)_{j=1}^n\in\T^n.
	\]
	The image is dense by Kronecker's theorem. For $n=\infty$ take a
	countably infinite family with the same independence property.
	Density in $\T^\N$ follows by considering the finite projections.
	This product contains closed copies of all finite-dimensional tori.
	In each case $G$ is countable and metrizable, hence zero-dimensional.
	By Fact~\ref{f:SmSt} with $H=\{e\}$, $\beta_G G$ is the indicated
	compact completion.
\end{proof}
\end{samepage}

\sk
\medskip
\centerline{\textbf{Chapter~\ref{ch:enveloping}}}
\nopagebreak\smallskip
\nt\textbf{Exercise~\ref{e:2casc}.}\par\nopagebreak
\begin{proof}
For $n\in\Z$ we have $\sigma^n(x)=x^{2^n}$. Thus the pointwise
limits as $n\to+\infty$ and $n\to-\infty$ are, respectively,
$a=\mathbf{1}_{\{1\}}$ and $b=1-\mathbf{1}_{\{0\}}$.
Extending $n\mapsto\sigma^n$ by $+\infty\mapsto a$ and
$-\infty\mapsto b$ gives a continuous map from $S$ into $[0,1]^{[0,1]}$.
Evaluation at any $x\in(0,1)$ shows that it is injective.
By compactness of $S$ and density of $\Z$ it is a homeomorphism
onto the enveloping semigroup.

Both $a$ and $b$ fix $0,1$ and take values in $\{0,1\}$.
Thus $u\circ v=v$ for $u,v\in\{a,b\}$, whereas
$\sigma^n\circ u=u\circ\sigma^n=u$. Hence the extended map is
a semigroup isomorphism. In particular, $a\circ b=b\ne a=b\circ a$.

Right translation by either end is constant, and translation by
any integer is an order homeomorphism. Thus $S$ is right topological.
For distinct $s,t\in\{-\infty,+\infty\}$ and integers $n\to t$,
we have $s+n=s$ but $s+t=t$. Hence $\Lambda(S)=\Z$.
\end{proof}

\sk
\nt\textbf{Exercise~\ref{ex:ellis-center}.}\par\nopagebreak
\begin{proof}
For $x\in X$ the map $\pi_x\colon E\to\overline{Sx}$, $q\mapsto qx$,
is a quotient map by compactness. Since $\pi_xL_p=p\pi_x$ and the $\pi_x$ determine
the topology of $E$, $L_p$ is continuous iff $p$ is continuous on
each orbit closure.

For commutative $S$ each $j(s)$ commutes with $E$ by continuity
of both translations by $j(s)$. Thus for $p\in\Lambda(E)$ the
continuous maps $q\mapsto pq$ and $q\mapsto qp$ agree on the dense
set $j(S)$, hence on $E$. The converse follows by right continuity.
\end{proof}

\sk
\nt\textbf{Exercise~\ref{ex:adjoint-orbit}.}\par\nopagebreak
\begin{proof}
If $\psi(z)=1$ for some $z\in B_V$, then for every $\phi\in B_{V^*}$
the contraction $Tx=\phi(x)z$ satisfies $T^*\psi=\phi$.
Conversely, take $v\in S_V$ and choose $\phi\in S_{V^*}$ with
$\phi(v)=1$ by Hahn--Banach. If $\phi=T^*\psi$ for a contraction $T$,
then $\psi(Tv)=1$ and $\|Tv\|\le1$.

For $\psi=(2^{-n})_{n\ge1}$ we have $\|\psi\|_1=1$. Equality in
$|\sum_{n\ge1}2^{-n}x_n|\le1$ for $x\in B_{c_0}$ would force
$|x_n|=1$ for all $n$. Thus the orbit is proper, and it is norm dense
by Lemma~\ref{l:transit}(3).
\end{proof}

\sk
\nt\textbf{Exercise~\ref{ex:disk-injectivity}.}\par\nopagebreak
\begin{proof}
Put $a=(\exp(2\pi ir))_{0<r\le1}\in\T^{(0,1]}$ and let $K$ be the
closure of $\{a^n:n\in\Z\}$. Each $b\in K$ acts by $z\mapsto b_{|z|}z$
for $z\ne0$ and fixes $0$. This gives a continuous injection of $K$
into $D^D$ taking $a^n$ to $T^n$, hence identifies $K$ with $E(D)$.
The cascade on $K$ is translation by $a$. The translation action of
$K$ on itself induces a continuous action on $P(K)$. Thus every
element of $E(P(K))$ is induced by a translation of $K$ and is
determined by its restriction to $K$. Hence $K$ is injective.

Every $h\in C(K)$ has norm compact translation orbit, so
$n\mapsto h(a^n)$ is almost periodic. Yet for $f(z)=\operatorname{Re}z$
and Lebesgue measure $\lambda$ on $[0,1]\subset D$ we have
$m(f,\lambda)(n)=\int_0^1 r\cos(2\pi nr)\,dr
=\tfrac12\mathbf{1}_{\{0\}}(n)$. Distinct translates have distance
$1/2$ in the supremum norm. Apply Definition~\ref{d:inj}(3).
\end{proof}

\medskip
\begin{samepage}
\centerline{\textbf{Chapter~\ref{s:Ban}}}
\nopagebreak\smallskip
\nt\textbf{Exercise~\ref{ex:light-c0}.}\par\nopagebreak
\begin{proof}
(1) Since $x_n\to0$ for each $x\in c_0$, we have $e_n\to0$
weak-star. Each $e_n$ is isolated in $X$ by the $n$-th coordinate.
Thus $X$ is a compact convergent sequence and every nonempty subset
has a relatively isolated point.

(2) The functional $(1,1,\ldots)\in\ell_\infty$ isolates $0$ in
the weak topology of $X$. Both the weak and the norm topologies
on $X$ are therefore discrete.

(3) The weak-star convergence $e_n\to0$ is not norm convergence.

(4) All permutations fix $0$, but they can send any $e_n$ to
$e_1$. Thus no neighborhood of $0$ is mapped into
$X\setminus\{e_1\}$ by all of them.
\end{proof}
\end{samepage}

\sk
\nt\textbf{Exercise~\ref{ex:powers-fragments}.}\par\nopagebreak
\begin{proof}
(1) The functions $x^n$ converge pointwise to $\ch_{\{1\}}$.
Apply Lemma~\ref{l:FrFa}(3). For $x_m=1-1/(m+1)$ we have
$\lim_n\lim_m x_m^n=1$ and $\lim_m\lim_n x_m^n=0$.

(2) The family $H$ is tame by Example~\ref{ex:tame}(1), hence
eventually fragmented by Theorem~\ref{f:sub-fr}.

(3) For $0<x<y<1$ and $0<\eps<1/2$ a piecewise linear member of
$H$ sends $x,y$ to $\eps,1-\eps$, respectively. Hence $\rho_H(x,y)=1$.
In particular no nonempty open subinterval is a common small
fragment for $H$. This also proves the remaining assertion in (2).
\end{proof}

\sk
\nt\textbf{Exercise~\ref{ex:sequential-evaluation}.}\par\nopagebreak
\begin{proof}
Apply Lemma~\ref{l:seq-cont} for sequential continuity.
Let $\lambda$ be Lebesgue measure. For each finite $A\subset X$
take an open $U\supseteq A$ with $\lambda(U)<1/2$. Choose
$f_A\in C(X,[0,1])$ vanishing on $A$ and equal to $1$ off $U$.
Directed by inclusion of finite sets, $f_A\to0$ pointwise, whereas
$(Tf_A)(\lambda)>1/2$ for every $A$.
\end{proof}

\medskip
\begin{samepage}
\centerline{\textbf{Chapter~\ref{s:SmallFam}}}
\nopagebreak\smallskip
\nt\textbf{Exercise~\ref{ex:DFJP-distance}.}\par\nopagebreak
\begin{proof}
The middle term is $\sup_{u\in j(B_V)}|u(x)-u(y)|$.
By \eqref{F0}, $F\subseteq j(B_V)\subseteq 2^n W+2^{-n}B_{C(X)}$.
Passing from $F$ to its absolutely convex hull $W$ does not change
the supremum of $|f(x)-f(y)|$. The two bounds follow. For the upper
bound first choose $n$ with $2^{1-n}<\varepsilon/2$ and then use
equicontinuity. The lower bound gives the converse.
\end{proof}
\end{samepage}

\sk
\begin{samepage}
\nt\textbf{Exercise~\ref{ex:Hilbert-kernels}.}\par\nopagebreak
\begin{proof}
Given an embedding $h$, take $k_v(x,y)=\langle h(x)v,h(y)v\rangle$
on the underlying real Hilbert space. The first condition follows
from $\|h(s)u\|\le\|u\|$ applied to finite linear combinations
of the vectors $h(x)v$. The second follows from injectivity.

Conversely, for each $k$ take formal vectors
$v_x$ with $\langle v_x,v_y\rangle=k(x,y)$, factoring out the null
space and completing. By (1),
\[
  \Big\|\sum_i c_i v_{sx_i}\Big\|^2
  =\sum_{i,j} c_ic_j k(sx_i,sx_j)
  \le \sum_{i,j} c_ic_j k(x_i,x_j)
  =\Big\|\sum_i c_i v_{x_i}\Big\|^2.
\]
Thus $T_sv_x=v_{sx}$ defines a contraction and $T_sT_t=T_{st}$.
The entries $\langle T_sv_x,v_y\rangle=k(sx,y)$ are continuous
in $s$. By density and contractivity this gives weak operator
continuity. Since $T_xv_e=v_x$, (2) makes the direct sum faithful.
Its matrix entries are uniform limits of finite sums, and compactness
gives the embedding.

If $S$ is metrizable, $S^2\setminus\Delta$ is Lindel\"of.
The sets of pairs separated by each $k$ are open, since
$x\mapsto T_xv_e$ is weakly continuous. Choose a countable
subcover. The corresponding kernels $k_n$ satisfy
$|k_n(x,y)|\le k_n(e,e)$ by contractivity. Hence
$\sum_{n\ge1}2^{-n}k_n/(1+k_n(e,e))$ converges uniformly and
has both properties.
\end{proof}
\end{samepage}

\sk
\begin{samepage}
\nt\textbf{Exercise~\ref{ex:HNS-step}.}\par\nopagebreak
\begin{proof}
(1) Write $x_m=T^mx$ and let $\mathbf i$ be the constant sequence
with value $i$, $i=0,1$. The jump from $0$ to $1$ isolates each $x_m$. We have
$x_m\to\mathbf 1$ as $m\to+\infty$ and $x_m\to\mathbf 0$ as $m\to-\infty$.
These are all the points of $X$. Every nonempty subset has a
relatively isolated point, giving HNS and HAE.

(2) Besides the shifts we get just $p_0,p_1$, where
$p_i(x_m)=\mathbf i$ and both constants are fixed. Indeed, the
limits of $T^n$ in the two directions follow pointwise from (1).
The resulting set is compact, hence closed. We have
$T^np_i=p_iT^n=p_i$ and $p_ip_j=p_j$.

(3) Theorem~\ref{t:GMU2} gives Asplund representability. Each $p_i$ is discontinuous at the
opposite end of $X$, so $X$ is not WAP by Theorem~\ref{t:E}(3).
Use Theorem~\ref{t:mywap}(3).
\end{proof}
\end{samepage}

\medskip
\begin{samepage}
\centerline{\textbf{Chapter~\ref{ch:low-complexity}}}
\nopagebreak\smallskip
\nt\textbf{Exercise~\ref{ex:Asp-step-means}.}\par\nopagebreak
\begin{proof}
We have $f(n)=(T^nx)(0)$, so $f$ comes from the compact HNS
system of Exercise~\ref{ex:HNS-step}. For $N\geq1$ let $m_N^+$
and $m_N^-$ be the averaging means over $\{0,\ldots,N-1\}$ and
$\{-N,\ldots,-1\}$, respectively. Translation by $k\in\Z$ changes
either average of $u\in\Asp(\Z)$ by at most $2|k|\|u\|/N$.
Hence any weak$^*$ cluster points $m^+$ and $m^-$ of these
sequences of means are invariant. Since $m^+(f)=1$ and $m^-(f)=0$,
take $m_a=am^++(1-a)m^-$.
\end{proof}
\end{samepage}

\sk
\begin{samepage}
\nt\textbf{Exercise~\ref{ex:dual-cont-vectors}.}\par\nopagebreak
\begin{proof}
If $\psi\in c$, choose $N$ so that the tail after $N$ has diameter
less than $\eps$. Then $\|g\psi-\psi\|<\eps$ whenever $g$ fixes
$1,\ldots,N$. Conversely, continuity at the identity gives such
an $N$ for each $\eps>0$. Taking the transposition of any $i,j>N$
we obtain $|\psi_i-\psi_j|<\eps$. Thus $\psi$ is Cauchy.
\end{proof}
\end{samepage}

\sk
\begin{samepage}
\nt\textbf{Exercise~\ref{ex:sign-topologies}.}\par\nopagebreak
\begin{proof}
Write $\tau_p$ for pointwise convergence of the signs and $\tau_d$
for the discrete topology. In the order
$(\mathrm{WOT},\mathrm{SOT},\mathord{*}\mathrm{SOT})$ the answers are
\[
c:\quad(\tau_p,\tau_d,\tau_p),\qquad
l_1:\quad(\tau_p,\tau_p,\tau_d).
\]
Testing on the unit vectors and coordinate functionals recovers
each sign already in WOT. On $l_1$ pointwise convergence gives
strong convergence by density of the finitely supported vectors
and the common norm bound. The same argument applies to the adjoints
on $c^*=l_1(\N\cup\{\infty\})$, since the limit functional is fixed.
Finally, the images of $\mathbf1$ under distinct sign changes are
at distance $2$ in $c$ and in $l_\infty=l_1^*$.
\end{proof}
\end{samepage}

\filbreak
\begin{samepage}
\centerline{\textbf{Chapter~\ref{s:SUC}}}
\nopagebreak\smallskip
\nt\textbf{Exercise~\ref{ex:SUC-binary}.}\par\nopagebreak
\begin{proof}
(1) In any basic neighborhood of $x$ we can change a free
coordinate and then bring it to the first position. Hence
$Eq_X=\emptyset$. If $x$ is eventually constant, prescribing the
positions of its finitely many exceptional entries isolates $x$
in its orbit. Thus $x\in LE_X\subseteq\SUC_X$ by
Lemma~\ref{l:LE}. If both symbols occur infinitely often, a
transposition outside any prescribed finite set can interchange
opposite symbols. Bringing one of these positions to the first
coordinate shows that $x\notin\SUC_X$.\par\nopagebreak

(2) Fix $x_0$ with infinitely many occurrences of both symbols.
For each $n$ and $a,b\in X$, choose $2n$ distinct indices $i_j,k_j>n$ with
$x_0(i_j)=a(j)$ and $x_0(k_j)=b(j)$ for $1\leq j\leq n$.
Let $s_n$ interchange each $i_j,k_j$ and fix the other indices.
Choose $g_n$ with $g_ni_j=j$. Then $s_n\to e$, $g_nx_0\to a$
and $g_ns_nx_0\to b$. Apply Lemma~\ref{qle-proximal} and use
density of the eventually constant sequences.
\end{proof}
\end{samepage}

\sk
\begin{samepage}
\nt\textbf{Exercise~\ref{ex:SUC-partitions}.}\par\nopagebreak
\begin{proof}
By translation consider $h_n\to e$. If infinitely many terms
are nonidentity, choose a subsequence with $h_{n_j}b_j=c_j\ne b_j$
and the pairs $\{b_j,c_j\}$ disjoint. Indeed, all previously
chosen indices are eventually fixed. None of the $h_{n_j}$
preserves the set $\{b_j:j\geq1\}$, a contradiction. The continuous
identity map to the usual Polish group $S(\N)$ embeds each compact
subset. An infinite compact metrizable space contains a nontrivial
convergent sequence, so every compact subset is finite. Each basic
subgroup contains a transposition in an infinite cell. Thus the
group is nondiscrete, whereas a $k$-space with only finite compact
subsets would be discrete in this Hausdorff setting.
\end{proof}
\end{samepage}

\sk
\begin{samepage}
\nt\textbf{Exercise~\ref{ex:SUC-normal}.}\par\nopagebreak
\begin{proof}
Restriction to $N$ preserves the SUC property. Thus for $x\in X$
and $F\in C(X)$ the function $n\mapsto F(nx)$ on $N$ is constant,
so $N$ fixes $X$ pointwise. As $\pi\colon G\to G/N$ is open,
$\pi\times\id_X$ is a quotient map, giving joint continuity.
The image of each neighborhood in Definition~\ref{d:SUC}(1)
works for the quotient action. Conversely, take inverse images
of neighborhoods to lift a SUC action. Now use
Definition~\ref{d:SUC}(5) and surjectivity of $\pi$.
For the product take $N=H_+[0,1]\times\{e\}$ and apply
Theorem~\ref{interval}. Since $C(K)=\AP(K)$, all the pullbacks
are almost periodic.
\end{proof}
\end{samepage}

\filbreak
\begin{samepage}
\centerline{\textbf{Chapter~\ref{s:Rostame}}}
\nopagebreak\smallskip
\nt\textbf{Exercise~\ref{ex:HNS-subshifts}.}\par\nopagebreak
\begin{proof}
For $u(\omega)=\omega(1_G)$ we have $X_u=X$. By Theorem~\ref{t:AspF},
$X$ is HNS iff the coordinates $uG$ form a fragmented family.
Since $\Delta$ is finite, this means that each nonempty subset has
a relatively open singleton (a nonempty piece on which all coordinates
are constant). By Theorem~\ref{t:countDetermined}, fragmentation is
also equivalent to separability of each $\pi_A(X)$ in the uniformly
discrete sup metric for countable $A$, giving (3). For countable
$G$ take $A=G$.
\end{proof}
\end{samepage}

\sk
\begin{samepage}
\nt\textbf{Exercise~\ref{ex:interval-E}.}\par\nopagebreak
\begin{proof}
Both conditions pass to pointwise limits. Conversely, on any finite
set containing $0,1$ prescribe the strictly increasing values
$(1-\eps)p(x)+\eps x$, $0<\eps<1$. Linear interpolation gives a
homeomorphism approximating $p$ within $\eps$ on this set.
\end{proof}
\end{samepage}

\sk
\begin{samepage}
\nt\textbf{Exercise~\ref{ex:double-circle-product}.}\par\nopagebreak
\begin{proof}
The angles add. The outer $P_\theta^\varepsilon$ chooses the lift
with sign $\varepsilon$, whereas rotations preserve the signs.
The formulas give precisely the idempotents $R_0,P_0^-,P_0^+$.
Since $A\ne\varnothing$, opposite signs give distinct maps at each
angle. Thus $P_\theta^\varepsilon$ does not commute with $P_0^\delta$
for $\delta\ne\varepsilon$. The algebraic center, hence also the
topological center (Exercise~\ref{ex:ellis-center}), consists of the $R_h$.
\end{proof}
\end{samepage}

\filbreak
\begin{samepage}
\centerline{\textbf{Chapter~\ref{s:MedianAlg}}}
\nopagebreak\smallskip
\nt\textbf{Exercise~\ref{ex:med-support}.}\par\nopagebreak
\begin{proof}
The median is again nonincreasing and its support consists of the
indices in at least two of the three supports. These are initial
segments, so the length of the resulting segment is the median of
their lengths. Each interval is supported on the union of the two
endpoint supports, hence has finite rank. In every basic neighborhood
of $x$ one can append arbitrarily many equal, sufficiently small
positive terms to its positive entries. Thus the length is unbounded
on every nonempty open set.
\end{proof}
\end{samepage}

\sk
\begin{samepage}
\nt\textbf{Exercise~\ref{ex:med-rational}.}\par\nopagebreak
\begin{proof}
The interval uniformity gives $\widehat{\Q}=[-\infty,+\infty]$.
Use the final rays as coordinates of $\Q^R$, since the other
halfspaces are their complements. Over a finite $t$ the values for
all cuts strictly below or above $t$ are forced, respectively $1$
and $0$. At an irrational cut there is one remaining coordinate,
with the two possible values given by approaching from either side.
At a rational $t$ the rays $[t,\infty)$ and $(t,\infty)$ give
$(0,0),(1,0),(1,1)$, realized from the left, at $t$ and from the right.
Each endpoint has just one lift. Distinct irrational cuts give
uncountably many distinct clopen sets. A compact metrizable space
has only countably many, since each is a finite union of basic open
sets from a countable base.
\end{proof}
\end{samepage}

\sk
\begin{samepage}
\nt\textbf{Exercise~\ref{ex:med-permutation}.}\par\nopagebreak
\begin{proof}
Every interval is finite and adjacent subsets differ by one element.
Thus every wall is a coordinate wall by Proposition~\ref{p:med-Roller}.
Finite subsets are dense in $2^I$, giving both identifications.
Distinct coordinate walls cross, so Theorem~\ref{t:med-orbit-test}(1)
gives the assertion about tameness. If all orbits in $I$ are finite,
every finite set of coordinates is contained in a finite invariant
one, giving equicontinuity. Conversely, equicontinuity implies tameness.
\end{proof}
\end{samepage}

\filbreak
\begin{samepage}
\centerline{\textbf{Chapter~\ref{s:GenAmenTam}}}
\nopagebreak\smallskip
\nt\textbf{Exercise~\ref{ex:circ-metrizable}.}\par\nopagebreak
\begin{proof}
For countable $X$ apply Lemma~\ref{l:Limit}. The remainder
$Z=M(G)$ is a closed subspace of $\beta_G X$. If $Z$ is metrizable,
the complement of its diagonal in $Z^2$ is Lindel\"of. Cover it
by the open sets $\{(u,v):q_F(u)\ne q_F(v)\}$ and take a countable
subcover. The union of the corresponding finite supports contains
every $x\in X$, since $q_F(x^-)=q_F(x^+)$ whenever $x\notin F$.
\end{proof}
\end{samepage}

\filbreak
\begin{samepage}
\nt\textbf{Exercise~\ref{ex:four-circle-orbits}.}\par\nopagebreak
\begin{proof}
By Remark~\ref{R:Factors} the four sets are invariant. On each of
the first three the action is equivalent to the doubly transitive
action on $\Q_\circ$. To match two ordered pairs of distinct
irrational points, match the rational points in each of the two
complementary arcs by increasing bijections. These exist by
Cantor's theorem and together give a circular automorphism whose
extension takes the first pair to the second. Thus each set is a
doubly transitive orbit. If $G_x\subsetneq L\leq G$, then $Lx$
contains a second point and hence the whole orbit by transitivity
of $G_x$ on the other points. Thus $G=LG_x=L$.
\end{proof}
\end{samepage}

\filbreak
\begin{samepage}
\nt\textbf{Exercise~\ref{ex:circle-two-topologies}.}\par\nopagebreak
\begin{proof}
Fixing a finite rational partition of mesh less than $\varepsilon$
moves every point of $\T$ by less than $\varepsilon$. Thus
$\tau_c\subseteq\tau_p$. Nonzero rational rotations tending to
the identity in $\tau_c$ never fix $q$, proving strictness.
Since $H$ is open in $\tau_p$, the first quotient is discrete.
For $\tau_c$ the orbit map $g\mapsto gq$ is continuous into the
usual rational circle and has the continuous section sending $r$
to rotation by $r-q$. Hence the second quotient has precisely
that topology and $H$ is not co-minimal. Cutting at $q$ identifies
$H$ in its pointwise topology with $\Aut(\Q,<)$, which is extremely
amenable by Pestov's theorem \cite[Theorem~5.4]{Pest-old}.
\end{proof}
\end{samepage}

\filbreak
\begin{samepage}
\centerline{\textbf{Chapter~\ref{ch:TopGr}}}
\nopagebreak\smallskip
\nt\textbf{Exercise~\ref{mainlemma}.}\par\nopagebreak
\begin{proof}
Put $p=2k$. If both iterated limits of $\|u_n+v_m\|_p$ exist in
$\R$, fixing a row and a column shows that both sequences are bounded.
By the binomial formula
\[
\|u_n+v_m\|_p^p=\|u_n\|_p^p+\|v_m\|_p^p+
\sum_{i=1}^{p-1}\binom{p}{i}\int_\Omega u_n^{p-i}v_m^i\,d\mu.
\]
For $1\leq i<p$ the powers are bounded in the reflexive spaces
$L_{p/(p-i)}(\mu)$ and $L_{p/i}(\mu)$, respectively. Pass to
subsequences so that the norms of $u_n,v_m$ converge and, for every
$i$, $u_n^{p-i}\rightharpoonup a_i$ and $v_m^i\rightharpoonup b_i$.
By H\"older's inequality both iterated limits of the $i$-th integral
are $\int_\Omega a_i b_i\,d\mu$. Taking the $p$-th root gives DLP.
Replace $v_m$ by $-v_m$ and apply Lemma~\ref{lemmagr}.
\end{proof}
\end{samepage}

\filbreak
\begin{samepage}
\nt\textbf{Exercise~\ref{ex:Hilb-open}.}\par\nopagebreak
\begin{proof}
One implication follows by restriction. Conversely, extend each
continuous normalized positive definite function on $H$ by zero on
$G\setminus H$. The extension is continuous since $H$ is clopen.
For the extended function $\varphi$ the matrix $(\varphi(g_i^{-1}g_j))$ splits into positive semidefinite
blocks indexed by the left cosets of $H$, since $g_i^{-1}g_j\in H$
iff $g_iH=g_jH$. Thus the extensions are positive definite. They
separate $e$ from closed sets missing it, using also the extension
of the constant $1$ on $H$. Hence $G$ is Hilbert representable.

A uniform embedding of $(G,\U_L)$ restricts to one of $(H,\U_L)$.
For amenable $H$ apply the averaging argument preceding
Question~\ref{q:unif-repr} and then the first assertion.
\end{proof}
\end{samepage}

\filbreak
\begin{samepage}
\nt\textbf{Exercise~\ref{ex:DLP-renorm}.}\par\nopagebreak
\begin{proof}
In finite dimension, two sequences with finite iterated limits of
the distances are bounded and hence admit convergent subsequences.
Now let $V$ be infinite-dimensional. Choose a normalized basic
sequence $(x_i)$ and extend its uniformly bounded coordinate
functionals $f_i$ to $V$ by Hahn--Banach. By a diagonal selection
and a further subsequence we may assume that
$\alpha_i=\lim_j\|x_i+x_j\|$ exists for every $i$ and
$\alpha_i\to\alpha$. Relabel the corresponding functionals as well.
By symmetry both iterated limits of $\|x_{2n}+x_{2m-1}\|$ are $\alpha$.

Put $p(x)=\sup_{i<j}|f_{2i}(x)+f_{2j-1}(x)|$. This is a continuous
seminorm bounded by $2\sup_i\|f_i\|\cdot\|x\|$. By biorthogonality,
$p(x_{2n}+x_{2m-1})$ is $2$ if $n<m$ and $1$ otherwise.
Thus for the equivalent norm $\|\cdot\|+tp$ the two iterated limits
are $\alpha+2t$ and $\alpha+t$. They differ for every $t>0$.
\end{proof}
\end{samepage}

\filbreak
\begin{samepage}
\centerline{\textbf{Chapter~\ref{s:LipFree}}}
\nopagebreak\smallskip
\nt\textbf{Exercise~\ref{ex:diff-completion}.}\par\nopagebreak
\begin{proof}
For $b=\Delta a$ we have $\sum_{n=0}^{N-1}b_n=a_N\to0$.
Conversely, if $\sum_{n\geq0}b_n$ converges to zero, its partial
sums starting with $a_0=0$ give the required $a$.
The range is dense in $c_0$. Indeed, to a finitely supported
sequence of sum $s$ append $k$ terms equal to $-s/k$ beyond its
support. The resulting sequence lies in the range and the error
in the supremum norm is $|s|/k$. Now use the isometry of
Example~\ref{e:ForTopometricRevised}.
\end{proof}
\smallskip
\nt\textbf{Exercise~\ref{ex:cyclic-Lip}.}\par\nopagebreak
\begin{proof}
Write $m_v=mat_{f,v}$. The continuous map
$\Phi_v\colon K_f\to\R^G$, $\Phi_v(\psi)(t)=\psi(t^{-1}v)$,
satisfies $\Phi_v(g\psi)(t)=\Phi_v(\psi)(tg)$ and $\Phi_v(f)=m_v$.
Thus its image is the cyclic system $X_{m_v}$ by
Lemma~\ref{l:prop}(3). Since $m_v\in\RUC(G)$, Lemma~\ref{l:classes}(1)
identifies each of the three function classes with the corresponding
property of $X_{m_v}$.

For $v$ in a dense subset of $M$ the maps $\Phi_v$ separate points
of $K_f$, as we see by taking $t=e$. Hence $K_f$ embeds into the
product of these factors. Now use stability under factors, products
and closed subsystems (Lemmas~\ref{l:HNS-prop}(1) and~\ref{l:both}(1)).
For WAP use isometric pullback for factors and the closed algebra
property with Stone--Weierstrass for products and closed subsystems.
\end{proof}
\smallskip
\nt\textbf{Exercise~\ref{ex:ball-orbits}.}\par\nopagebreak
\begin{proof}
The extreme points of the ball are precisely $\pm e_\gamma$,
so the isometries act by signed permutations. A finite coordinate
orbit gives a finite orbit $Ge_\gamma$. Take $F=Ge_\gamma$ and
$\varepsilon=2$ in Proposition~\ref{p:horo-fixed}(3) and apply
Corollary~\ref{c:StableBanach}.

Conversely, adapt the argument of Lupini~\cite[Proposition~10.4]{Lupini-Lip}.
For $u\in C$ put $D_\gamma(u)=2-u(e_\gamma)-u(-e_\gamma)$.
Since $D_\gamma(\mu_a)=2|a_\gamma|$, for every finite $F\subseteq\Gamma$
we have $D_\gamma(u)\geq0$ and $\sum_{\gamma\in F}D_\gamma(u)\leq2$
by affinity and weak-star continuity. If $u$ is fixed, $D_\gamma(u)$
is constant on coordinate orbits. If all orbits are infinite, all
these numbers vanish.

For $x\in B_{\ell_1(\Gamma)}$ supported on $F$ we have
$0\leq\|x\|_1-u(x)\leq\sum_{\gamma\in F}D_\gamma(u)$.
Indeed, for $u=\mu_a$ this follows by summing
$0\leq |x_\gamma|+|a_\gamma|-|x_\gamma-a_\gamma|\leq2|a_\gamma|$,
and the inequalities pass to $C$. By density $u=\mu_{\0}$,
so there is no fixed point in the affine boundary.
\end{proof}
\end{samepage}

\medskip
\filbreak
\centerline{\textbf{Chapter~\ref{ch:selected}}}
\nopagebreak\smallskip
\nt\textbf{Exercise~\ref{ex:ury-conj}.}\par\nopagebreak
\begin{proof}
Fix $a\in\mathbb U$. By universality and ultrahomogeneity choose
$x_n\in G$ with $d(x_na,a)=n$. For every bounded Lipschitz function
$\psi$ on $[0,\infty)$ the function $x\mapsto\psi(d(xa,a))$ belongs
to $\RUC(G_c)$, since
$|d(hxh^{-1}a,a)-d(xa,a)|\leq2d(ha,a)$.
Every bounded real sequence extends to such a $\psi$ by linear
interpolation (constant before the first integer). Thus every bounded
real sequence extends continuously to the closure of $\{x_n:n\in\N\}$
in $\beta_G G_c$, which therefore is homeomorphic to $\beta\N$.
\end{proof}

\smallskip
\nt\textbf{Exercise~\ref{ex:toral-shear}.}\par\nopagebreak
\begin{proof}
Put $f(x,y)=\cos(2\pi x)$. For any binary sequence $(\eta_n)_{n\geq0}$
let $y=\sum_{n\geq0}2\eta_n/4^{n+1}$. The fractional part of $4^ny$
lies in $[0,1/6]$ if $\eta_n=0$ and in $[1/2,2/3]$ otherwise.
Thus $f(T^{4^n}(0,y))=\cos(2\pi4^ny)$ is at least $1/2$ or at most
$-1/2$, respectively. The sequence $(f\circ T^{4^n})$ is independent.
Apply Theorem~\ref{t:tame-f}.

Since $T^k(x,y)=(x+ky,y)$, points in a rectangle of side lengths
$\eps/2$ and $\eps/(2N)$ stay within $\eps$ of each other in the
max metric for $0\leq k<N$. For fixed $\eps$ only $O_\eps(N)$
such rectangles are needed to cover $\T^2$, giving zero entropy.
\end{proof}

\smallskip
\nt\textbf{Exercise~\ref{ex:radial-c0}.}\par\nopagebreak
\begin{proof}
(1) Let $0<r<R\leq2r$ and $u_n=(R-r)e_n$ for $n\geq2$.
For disjoint finite $I,J\subseteq\{2,3,\ldots\}$ put
$v=re_1+r\sum_{j\in J}e_j$. Then $\|v+u_i\|=r$ for $i\in I$ and
$\|v+u_j\|=R$ for $j\in J$. If $\varphi(r)\ne\varphi(R)$, the
translates $f(\cdot+u_n)$ are independent. Hence tameness forces
$\varphi$ to be constant on every $[r,2r]$, and so on $(0,\infty)$.
Conversely, if $f$ is constant off zero, it is a linear combination
of $\ch$ and $\ch_{\{0\}}$. The latter is the matrix coefficient
of $\delta_0$ with itself in the left regular representation of the
discrete group, hence WAP.

(2) The translates are the same on the discrete group. Apply (1)
and use continuity at zero.
\end{proof}

\printindex

\indexprologue[\smallskip]{\noindent\emph{Guiding problems.}
Representations of $G$-spaces (\ref{pr:GenActRepr}, \ref{pr:GenActRepr2})
and actions by automorphisms (\ref{pr:conj}).}
\begingroup
\linespread{0.97}\selectfont
\printindex[q]
\endgroup

\printindex[t]

\printindex[s]

\bibliographystyle{alpha}

\br

\end{document}